\documentclass[11pt,a4paper,oneside,openany]{book}
\usepackage[T1]{fontenc}
\usepackage[utf8]{inputenc}
\usepackage{lmodern}
\usepackage[a4paper,margin=26mm,headheight=15pt]{geometry}
\usepackage{amsmath,amssymb,amsthm,mathtools,bm}
\usepackage{booktabs,longtable,array,tabularx}
\usepackage{enumitem,microtype,xcolor}
\usepackage{tikz}
\usepackage{placeins,needspace}
\usetikzlibrary{arrows.meta,positioning}
\usepackage{fancyhdr}
\usepackage{cite}
\usepackage{hyperref}
\usepackage[nameinlink,noabbrev]{cleveref}
\crefname{subappendix}{Section}{Sections}\Crefname{subappendix}{Section}{Sections}
\crefname{subsubappendix}{Section}{Sections}\Crefname{subsubappendix}{Section}{Sections}
\definecolor{inkblue}{RGB}{29,64,102}
\definecolor{softblue}{RGB}{237,243,249}
\definecolor{eulerR}{HTML}{4B78B8}
\definecolor{eulerJ}{HTML}{38896D}
\definecolor{eulerJO}{HTML}{8464AC}
\definecolor{eulerPT}{HTML}{C47E22}
\definecolor{eulerPTO}{HTML}{AA6415}
\definecolor{eulerH}{HTML}{526172}
\definecolor{eulerSR}{HTML}{38896D}
\definecolor{eulerER}{HTML}{9B5D74}

\hypersetup{colorlinks=true,linkcolor=inkblue,citecolor=inkblue,urlcolor=inkblue,
 pdftitle={Symmetries and Spectra of Complex Matrices I: Classification, Hierarchy, and Intersections},
 pdfsubject={Membership criteria, parameter counts, and exact classification},
 bookmarksnumbered=true}
\setlist{topsep=4pt,itemsep=2pt,parsep=0pt}
\numberwithin{equation}{section}
\newtheorem{theorem}{Theorem}[section]
\newtheorem{proposition}[theorem]{Proposition}
\newtheorem{lemma}[theorem]{Lemma}
\newtheorem{corollary}[theorem]{Corollary}
\theoremstyle{definition}
\newtheorem{definition}[theorem]{Definition}
\newtheorem{example}[theorem]{Example}
\newtheorem{remark}[theorem]{Remark}
\newtheorem{caution}[theorem]{Scope note}
\DeclareMathOperator{\tr}{tr}
\DeclareMathOperator{\rank}{rank}
\DeclareMathOperator{\diag}{diag}
\DeclareMathOperator{\spec}{spec}
\DeclareMathOperator{\Span}{span}
\DeclareMathOperator{\GL}{GL}
\DeclareMathOperator{\vect}{vec}

\newcommand{\R}{\mathbb R}
\newcommand{\C}{\mathbb C}

\newcommand{\HH}{\mathcal H}
\newcommand{\QQ}{\mathcal Q}
\newcommand{\RR}{\mathcal R}
\newcommand{\GG}{\mathcal G}
\newcommand{\EE}{\mathcal E_{\R}}
\newcommand{\CC}{\mathcal C}
\newcommand{\PP}{\mathcal{PT}}
\newcommand{\PTO}{\mathcal{PT}_{\mathrm O}}
\newcommand{\JJ}{\mathcal J}
\newcommand{\JO}{\JJ_{\mathrm O}}
\newcommand{\UA}{\mathcal U_*}
\newcommand{\US}{\mathcal U_{\mathrm S}}
\newcommand{\CSym}{\mathcal S_{\C}}
\newcommand{\RSym}{\mathcal S_{\R}}
\newcommand{\QD}{\mathcal Q_{\mathrm D}}
\newcommand{\Nzero}{\mathcal N_0}
\newcommand{\JS}{\JJ_{\mathrm S}}
\newcommand{\UO}{\mathcal U_{\mathrm O}}
\newcommand{\VT}{\mathcal V_{\mathsf T}}
\newcommand{\VS}{\mathcal V_{\mathrm S}}
\newcommand{\VO}{\mathcal V_{\mathrm O}}
\newcommand{\Jskew}{\JJ_{\mathrm A}}
\newcommand{\Uskew}{\mathcal U_{\mathrm A}}
\newcommand{\Vskew}{\mathcal V_{\mathrm A}}
\newcommand{\MM}{\mathcal M}
\newcommand{\Gram}{\mathcal G_{\mathrm{pow}}}
\newcommand{\fnorm}[1]{\left\|#1\right\|_{\mathrm F}}

\newcommand{\mtr}{m_{\mathrm{tr}}}

\ifdefined\tikz\else\expandafter \fi
\RequirePackage{graphicx}
\newcommand{\bcode}[1]{\ensuremath{\mathord{\mathtt{#1}}}}
\newcommand{\ecode}[1]{\ensuremath{\mathord{\underline{\mathtt{#1}}}}}
\newsavebox{\depthsquarebox}
\newsavebox{\depthcirclebox}
\newsavebox{\depthbothbox}
\newcommand{\makedepthbox}[2]{\sbox{#1}{\tikz[baseline=(digit.base),x=1em,y=1em]{%
  \node[inner sep=0pt,outer sep=0pt] (digit) at (0,0) {$\mathtt{2}$};
  \ifnum#2=1 \draw[line width=.49pt] (-.51,-.51) rectangle (.51,.51);\fi
  \ifnum#2=2 \draw[line width=.49pt] (0,0) circle[radius=.51em];\fi
  \ifnum#2=3 \draw[line width=.49pt] (-.58,-.58) rectangle (.58,.58);
             \draw[line width=.42pt] (0,0) circle[radius=.45em];\fi}}}
\AtBeginDocument{\makedepthbox{\depthsquarebox}{1}%
 \makedepthbox{\depthcirclebox}{2}\makedepthbox{\depthbothbox}{3}}
\newcommand{\scaleddepth}[2]{\begingroup
  \sbox0{$\mathsurround=0pt#1\mathtt2$}%
  \resizebox{!}{1.39\ht0}{\usebox{#2}}\endgroup}
\DeclareRobustCommand{\sqdepth}{\mathord{\mathpalette\scaleddepth\depthsquarebox}}
\DeclareRobustCommand{\cirdepth}{\mathord{\mathpalette\scaleddepth\depthcirclebox}}
\DeclareRobustCommand{\bothdepth}{\mathord{\mathpalette\scaleddepth\depthbothbox}}
\newcommand{\fullpos}[3]{\underline{\bcode{#1}\,#2\mid #3}}
\newcommand{\codeslot}[1]{\ifx#1S\sqdepth\else\ifx#1O\cirdepth\else
 \ifx#1B\bothdepth\else\ifx#1-\varnothing\else\ifx#1.\mathord{\cdot}\else
 \ifx#1N\overline{\mathtt3}\else\mathtt{#1}\fi\fi\fi\fi\fi\fi}
\newcommand{\codedivider}{\mkern1.25mu\vert\mkern1.25mu}
\def\readlocation#1#2#3#4|#5\endlocation{\mathtt{#1#2#3}\codeslot{#4}\codedivider\codeslot{#5}}
\DeclareRobustCommand{\loc}[1]{\ensuremath{\mathord{\readlocation#1\endlocation}}}
\DeclareRobustCommand{\cset}[1]{\ensuremath{\mathcal A[\loc{#1}]}}
\newcommand{\projectbit}[1]{\ifnum#1=0\underline{\mathtt0}\else\mathtt1\fi}
\def\readbits#1#2#3#4|#5\endbits{\projectbit{#1}\projectbit{#2}\projectbit{#3}\projectbit{#4}\codedivider\codeslot{#5}}
\DeclareRobustCommand{\pcode}[1]{\ensuremath{\mathord{\readbits#1\endbits}}}
\ExplSyntaxOn
\NewDocumentCommand{\selectcode}{mmmmm}
  {
    \ensuremath{\mathord{\underline{
      \mathtt{#1#2#3}
      \tl_map_function:nN {#4} \codeslot
      \codedivider
      \tl_map_function:nN {#5} \codeslot
    }}}
  }
\ExplSyntaxOff
\newcommand{\windex}[1]{\if\relax\detokenize{#1}\relax\else,#1\fi}
\DeclareRobustCommand{\wcode}[2][]{\ensuremath{\mathord{\underline{\loc{#2}}\if\relax\detokenize{#1}\relax\else_{#1}\fi}}}
\DeclareRobustCommand{\catcodeword}[1]{\wcode{#1}}
\DeclareRobustCommand{\wmat}[2][]{\ensuremath{\mathord{W_{\underline{\loc{#2}}\windex{#1}}}}}

\newtheorem{mainthm}{Main Theorem}

\crefname{mainthm}{Main Theorem}{Main Theorems}
\Crefname{mainthm}{Main Theorem}{Main Theorems}
\title{Symmetries and Spectra of Complex Matrices I:\\
Classification, Hierarchy, and Intersections}
\newcommand{\email}[1]{\def\volumeemail{#1}}
\newcommand{\affiliation}[1]{\def\volumeaffiliation{#1}}
\author{Qing-hai Wang}
\email{qhwang@nus.edu.sg}
\affiliation{Department of Physics, National University of Singapore, Singapore 117551, Singapore}
\date{18 December 2026}
\makeatletter
\hypersetup{pdfauthor={\@author}}
\newcommand{\volumeauthorblock}{%
  {\large\@author\par}
  {\small\volumeaffiliation\par}
  {\small\href{mailto:\volumeemail}{\texttt{\volumeemail}}\par}
  \smallskip
  \@date}
\makeatother
\begin{document}
\frontmatter
\thispagestyle{empty}
\pdfbookmark[0]{Symmetries and Spectra of Complex Matrices I}{title}
\begin{center}
\vspace*{5mm}
{\large\scshape\color{inkblue} Volume I\par}
\medskip
{\huge\bfseries Symmetries and Spectra\\[2pt]of Complex Matrices\par}
\vspace{12pt}
{\LARGE\bfseries Classification, Hierarchy, and Intersections\par}
\vspace{6pt}
{\large Membership criteria, parameter counts, and exact classification\par}
\vspace{16pt}
\volumeauthorblock
\end{center}
\vspace{8pt}
\begin{center}\textbf{\large Abstract}\end{center}
\begingroup
\setlength{\leftskip}{.032\linewidth}
\setlength{\rightskip}{.032\linewidth}
Complex matrices with prescribed spectral, metric or symmetry properties
are widely used in physics and mathematics. We determine the complete
inclusion order of 21 such classes in every dimension. We fix coordinate
conjugation and the standard inner product. Each test may use its own
witness. From dimension eight onward the classes are distinct, with 28
covers, 83 strictly nested pairs and 127 incomparable pairs. We identify
all additional inclusions in smaller dimensions.

The main sequence links a real characteristic polynomial,
pseudo-Hermiticity, a real spectrum and a positive metric. Four branches
describe real conjugation, unitary similarity to the adjoint, antiunitary
symmetry and unitary similarity to the transpose. For pseudo-Hermitian
matrices, a five-digit code records all 21 memberships, one digit for the
main sequence and one per branch. For the adjoint equation, a symmetric
unitary witness guarantees a real orthogonal witness. These conditions
are incomparable on the antiunitary and transpose branches. We give
membership tests, maximal real dimensions and Euclidean closures for all
21 classes.

Certifying all failed inclusions requires one matrix in dimension one,
eight in dimension three and nine otherwise. Padding by distinct real
scalars outside each spectrum gives an optimal family of 16 base matrices
across all sizes. It has a unique shortest sublist at each size. From
dimension four, separating the adjoint class takes four witnesses from
this sublist, three from the eligible bases or one chosen freely.

We give a witness of minimum size for each of the 587 exact membership
patterns. All 587 first coexist in dimension sixteen. The number of
distinct intersections of one or more classes stabilizes at 586 in
dimension eight.

These notes were developed with the assistance of a series of OpenAI
ChatGPT models, from ChatGPT 5.6 Sol to ChatGPT 6.3 Astra.
\par
\endgroup
\vfill
\clearpage
\pdfbookmark[0]{Contents}{contents}
\tableofcontents
\mainmatter
\chapter{Classification in fixed coordinates}
\label{chap:introduction}\label{sec:conventions}
Which spectral, metric and symmetry conditions on a complex matrix
imply which others, and how does the answer depend on the dimension?
We compare twenty-one conditions in a fixed orthonormal basis, with
coordinate conjugation and the inner product held fixed. Each test
may choose its own witness. Our first result gives the complete
inclusion order. We then ask which combinations of memberships and
exclusions a single matrix can realize, and in what minimum size.

\section{Two examples and the classification problem}
\label{sec:opening-examples}
Write $A^*$ for entrywise conjugation and $K$ for conjugation of
vectors in the chosen basis. In this volume $\mathcal T=K$, and a parity
$\mathcal P$ is a real matrix with $\mathcal P^2=I$. Commutation of
$A$ with $\mathcal P\mathcal T$ means $A\mathcal P=\mathcal P A^*$.

\paragraph{Two coupled optical waveguides.}\label{phys:optical}
A direct realization of the symmetry studied in
\cite{BenderBoettcher1998,BenderReview2007} uses two optical modes with
balanced gain and loss. Let $\kappa$ denote the coupling and $\Gamma$ the
balanced effective gain and loss rate. After removing a common real
propagation constant, the coupled-mode equations of
\cite[Eq.~(1)]{RuterOptics} read
\[
 \mathrm i\frac{\mathrm{d}}{\mathrm{d}z}\begin{pmatrix}E_1\\E_2\end{pmatrix}
 =\begin{pmatrix}\mathrm i\Gamma/2&-\kappa\\
                  -\kappa&-\mathrm i\Gamma/2\end{pmatrix}
   \begin{pmatrix}E_1\\E_2\end{pmatrix},\qquad \kappa>0 .
\]
Measure distance in units of $1/\kappa$ and reverse the phase of the
second mode. With $\tau=\kappa z$, $\gamma=\Gamma/(2\kappa)$ and
$u=(E_1,-E_2)^{\mathsf T}$ we obtain $\mathrm i\,\mathrm{d}u/\mathrm{d}\tau=A_\gamma u$.
The generator and the exchange of the two coordinates are
\begin{equation}
 A_\gamma=\begin{pmatrix}\mathrm{i}\gamma&1\\1&-\mathrm{i}\gamma\end{pmatrix},\qquad
 \mathcal P=\sigma_x=\begin{pmatrix}0&1\\1&0\end{pmatrix}.
 \label{eq:gamma-model}
\end{equation}
Then $A_\gamma^{\mathsf{T}}=A_\gamma$, $A_\gamma\mathcal P=\mathcal P A_\gamma^{*}$, and
$A_\gamma^2=(1-\gamma^2)I$. The eigenvalues
$\pm\sqrt{1-\gamma^2}$ collide at $|\gamma|=1$.
The same real orthogonal parity $\mathcal P$ works throughout this family.
For $|\gamma|<1$ the two eigenvalues are real and distinct. At
$|\gamma|=1$ the matrix is nonzero with square zero, so it has only
one independent eigenvector. For $|\gamma|>1$ the eigenvalues form a
nonreal conjugate pair. Thus the symmetry survives both the loss of
a complete eigenbasis and the loss of a real spectrum. This is the
normalized symmetric two-level family of
\cite{BenderBrodyJones2002,BenderBrodyJonesErratum}. Positive metrics
provide a further connection between spectral reality and quantum
evolution \cite{Scholtz,MostafMetric2008}.

The distinction is visible in the output intensity. Separating even
and odd powers of $A_\gamma$ gives, for $\omega^2=1-\gamma^2\ne0$,
\[
 \mathrm{e}^{-\mathrm i\tau A_\gamma}
 =\cos(\omega\tau)I-\mathrm i\,\frac{\sin(\omega\tau)}{\omega}A_\gamma .
\]
Below threshold the amplitudes stay bounded. Above threshold one mode
grows exponentially. At the exceptional point $|\gamma|=1$ the series
terminates at $I-\mathrm i\tau A_\gamma$. For example, at $\gamma=1$
the input $(1,0)^{\mathsf T}$ gives $(1+\tau,-\mathrm i\tau)^{\mathsf T}$
and total intensity $(1+\tau)^2+\tau^2$. A real spectrum alone thus
allows quadratic growth of the intensity.

\paragraph{A magnetic flux through a triangle.}\label{phys:triangle}
Conversely, a Hermitian hopping Hamiltonian can have no real parity in
the site basis. A three-site loop with tunable hopping phases has been
realized using superconducting qubits \cite{RoushanFlux}. For a
single excitation, take unit hopping magnitudes, distinct site energies
$1,2,3$ and $\hbar=1$. Choose the phases so that the Hamiltonian is
\[
 B=\begin{pmatrix}
 1&\mathrm i&\mathrm i\\-\mathrm i&2&\mathrm i\\-\mathrm i&-\mathrm i&3
 \end{pmatrix}.
\]
Under $B\mapsto D^\dagger BD$ with $D=\diag(\mathrm{e}^{\mathrm i\theta_j})$,
each site phase cancels in the product $B_{12}B_{23}B_{31}=\mathrm i$.
Its argument $\pi/2$ is the oriented loop phase. Conjugation reverses
this phase, so no rephasing of the sites makes the hopping real.

The phase also determines the leading directional asymmetry. Write
$P_{j\leftarrow k}(t)=|(\mathrm{e}^{-\mathrm itB})_{jk}|^2$. Squaring
$-\mathrm it B_{21}-t^2(B^2)_{21}/2+O(t^3)$ gives
\[
 P_{2\leftarrow1}(t)=t^2|B_{21}|^2+
    t^3\operatorname{Im}\!\left[B_{12}(B^2)_{21}\right]+O(t^4).
\]
Here $B_{12}(B^2)_{21}=(B_{11}+B_{22})|B_{12}|^2+B_{12}B_{23}B_{31}$.
Hermiticity gives $P_{1\leftarrow2}(t)=P_{2\leftarrow1}(-t)$, so
the difference $P_{2\leftarrow1}(t)-P_{1\leftarrow2}(t)$ is
$2t^3+O(t^5)$.

Ruling out an arbitrary real parity takes a further step. If $BS=SB^*$
with $S$ real, the real parts give $[\diag(1,2,3),S]=0$, so $S$ is
diagonal. The imaginary parts give $s_j+s_k=0$ along every edge.
Going around the triangle yields $s_1=-s_1$ and hence $S=0$.
Nevertheless, if $B=V\Lambda V^\dagger$ with $V$ unitary and $\Lambda$
real diagonal, then $VKV^\dagger=(VV^{\mathsf T})K$ is a commuting
antiunitary involution. This is why the choice of conjugation matters.

\paragraph{What we classify.}
The objects being compared are sets of matrices. Witnesses include
metrics, parities and unitary intertwiners. We impose neither
irreducibility nor a spectral gap. This differs
from classifications that fix symmetry operators or identify systems
under a prescribed equivalence
\cite{BernardLeClair,Kawabata,ZhouLee,GarciaGarciaPT}.
Even the operation $A\mapsto\mathrm i A$ can change the answer,
as the scalars $1$ and $\mathrm i$ show. Matrices with identical
memberships can have different spectra and need not be similar.

\section{Notation and definitions of the twenty-one classes}

All matrices are finite dimensional, $A\in M_n(\C)$, and all unqualified
similarities are over $\C$. Write $A^{*}$ for entrywise complex conjugation,
$A^{\mathsf{T}}$ for transpose, and $A^\dagger=(A^{*})^{\mathsf{T}}$ for the Hermitian adjoint;
the star alone never denotes the adjoint. The imaginary unit is $\mathrm{i}$,
with $\mathrm{i}^2=-1$. We write $\mathrm{d}$ for differentials and
$\mathrm{e}$ for the base of natural logarithms. Parity and time reversal are written
$\mathcal P$ and $\mathcal T$, and the PT-symmetry class is $\PP$.
The upright subscript $\mathrm O$ in $\JO$ and $\PTO$ is the
capital letter O for orthogonal, not a spectral index.
Unrelated local matrix symbols $P,T$, such as polar factors and Schur
forms, retain their stated meanings. The map $K:v\mapsto v^{*}$ is fixed
by the chosen coordinate basis. Spectral multiplicities are algebraic
unless explicitly stated otherwise.
Formulas from references are transcribed into these conventions unless
source notation is explicitly under discussion.

Two decompositions will be used and must not be confused:
\begin{align}
 A&=X+\mathrm{i}Y,& X&=\frac{A+A^{*}}{2},&
 Y&=\frac{A-A^{*}}{2\mathrm{i}},\quad X,Y\in M_n(\R),\label{eq:real-imag}\\
 A&=H+\mathrm{i}G,& H&=\frac{A+A^\dagger}{2},&
 G&=\frac{A-A^\dagger}{2\mathrm{i}},\quad H^\dagger=H,\ G^\dagger=G.
 \label{eq:hermitian-parts}
\end{align}
In general $X\ne H$ and $Y\ne G$. For a complex-symmetric matrix, $X,Y$
are real symmetric; for a Hermitian matrix, $X$ is real symmetric and $Y$
is real skew-symmetric.

\begin{definition}[Antilinear symmetry]
An antilinear map satisfies $\Theta(cv+dw)=c^{*}\Theta v+
d^{*}\Theta w$. A commuting antilinear symmetry is by convention
\emph{invertible} and satisfies $A\Theta=\Theta A$. Every such map is
$\Theta=SK$ for a unique complex matrix $S$ in the fixed basis, and
\begin{equation}
 A\Theta=\Theta A\iff AS=SA^{*},
 \qquad \Theta^2=SS^{*}.\label{eq:intertwine}
\end{equation}
Thus $\Theta$ is an involution exactly when $SS^{*}=I$.
\end{definition}

\begin{caution}[Antilinear does not mean antiunitary]
Antiunitarity refers to the \emph{standard} positive inner product and requires
$S^\dagger S=I$. If $S$ is also real and $\Theta^2=I$, then $S^{\mathsf{T}}S=I$ and
$S^2=I$, hence $S=S^{\mathsf T}$. For a real nonsymmetric involution
$S$, the antilinear involution $SK$ therefore cannot be antiunitary.
The class $\PP$ allows such parities. Its subclass $\PTO$ requires
antiunitarity.
\end{caution}

\begin{definition}[The twenty-one classes]\label{def:hierarchy-classes}
For fixed $n$ each witness may depend on $A$. In the table, $\eta$ is
invertible Hermitian, $D$ is positive diagonal, $U,V$ are unitary and
$O$ is real orthogonal. Each equation requires the existence of its own
witness. A real orthogonal witness need not square to $I$ unless an
involution is specified.
\par\smallskip
{\small\renewcommand{\arraystretch}{1.12}
\begin{longtable}{@{}l>{\raggedright\arraybackslash}p{.30\linewidth}>{\raggedright\arraybackslash}p{.55\linewidth}@{}}
\toprule
Class & Name & Defining condition\\\midrule
\endhead
\multicolumn{3}{@{}l}{\emph{Main sequence}}\\*
$\CC$ & Real characteristic polynomial & $\chi_A(t)=\det(tI-A)\in\R[t]$.\\
$\GG$ & Pseudo-Hermitian & $A^\dagger\eta=\eta A$, equivalently $AS=SA^*$ for some complex $S$ with $SS^*=I$.\\
$\RR$ & Real spectrum & $\spec A\subseteq\R$, including defective matrices.\\
$\Nzero$ & Nonnegative in some Hermitian form & $\eta A\succeq0$. The form may be indefinite.\\
$\QQ$ & Quasi-Hermitian & $A^\dagger\eta=\eta A$ with $\eta>0$.\\
$\QD$ & Diagonal positive metric & $A^\dagger D=DA$.\\
$\HH$ & Hermitian & $A^\dagger=A$.\\
$\RSym$ & Real symmetric & $A=A^*=A^{\mathsf T}$.\\
\midrule
\multicolumn{3}{@{}l}{\emph{Real conjugation branch}}\\*
$\EE$ & Real-conjugate-symmetric & $AS=SA^*$ for some $S\in\GL(n,\R)$.\\
$\PP$ & PT-symmetric & $A\mathcal P=\mathcal P A^*$ with $\mathcal P$ real and $\mathcal P^2=I$.\\
$\PTO$ & Orthogonal-parity PT-symmetric & $A\mathcal P=\mathcal P A^*$ with $\mathcal P$ real orthogonal and $\mathcal P^2=I$.\\
\midrule
\multicolumn{3}{@{}l}{\emph{Adjoint branch}}\\*
$\JJ$ & Unitary similarity to the adjoint & $AU=UA^\dagger$, equivalently $AM=MA^\dagger$ with $M=M^\dagger=M^{-1}$.\\
$\JO$ & Orthogonal adjoint witness & $AO=OA^\dagger$.\\
$\JS$ & Symmetric unitary adjoint witness & $AU=UA^\dagger$ with $U^{\mathsf T}=U$.\\
\midrule
\multicolumn{3}{@{}l}{\emph{Antiunitary branch}}\\*
$\UA$ & Antiunitary symmetry & $AU=UA^*$.\\
$\US$ & Involutory antiunitary symmetry & $AU=UA^*$ with $U^{\mathsf T}=U$.\\
$\UO$ & Real orthogonal coefficient & $AO=OA^*$.\\
\midrule
\multicolumn{3}{@{}l}{\emph{Transpose branch}}\\*
$\VT$ & Unitarily equivalent to the transpose (UET) & $AV=VA^{\mathsf T}$.\\
$\VS$ & Unitarily equivalent to a complex-symmetric matrix (UECSM) & $AV=VA^{\mathsf T}$ with $V^{\mathsf T}=V$.\\
$\VO$ & Orthogonal transpose witness & $AO=OA^{\mathsf T}$.\\
$\CSym$ & Complex symmetric & $A^{\mathsf T}=A$.\\
\bottomrule
\end{longtable}}
The subscript $\mathrm S$ imposes transpose symmetry on a unitary
witness, while $\mathrm O$ requires that witness to be real orthogonal.
The alternative notation $\mathcal U_\dagger$ denotes $\mathcal J$.
In $\GG$ the Hermitian form $\eta$ may be indefinite.
\Cref{thm:pseudo} proves the equivalence between the metric and
antilinear formulations in the table.

We use $M$ for the Hermitian involution implementing adjoint symmetry
and $\mathcal P$ for PT parity. The metric $M$ can be complex, while
the defining PT parity is real. The matrices denoted $U$ in
$\mathcal J$, $\JS$, $\UA$ and $\US$ are chosen independently.
The class $\mathcal J$ is the involutory-metric case of pseudo-Hermiticity,
with metric $\eta=M$, $M=M^\dagger$ and $M^2=I$; it is also studied in \cite{Deng}.
It is contained in pseudo-Hermiticity, but positivity is not
assumed and it is not the definition of $\QQ$. In particular,
$\HH\subseteq\mathcal J$ by taking $\eta=I$.
The earlier two- and three-level construction in \cite{WangChiaZhang}
uses this involutory-metric condition, as does the two-level treatment
in \cite{WangIJTP}, while \cite{WangRSTA} distinguishes it from PT symmetry.\footnote{For $n\geq2$ the adjoint rule
$\mathcal{T}A\mathcal{T}=A^\dagger$ prescribed in \cite{WangChiaZhang,WangIJTP}
cannot be induced on all of $M_n(\C)$ by a fixed antilinear involution
on state vectors. Conjugation preserves product order, whereas taking
adjoints reverses it, and two matrices need not commute. For scalars
the rule agrees with $K$.
Their metric conditions remain valid as membership in $\mathcal J$.}

In the involutory antiunitary-symmetric class $\US$, the word
``involutory'' describes the antiunitary symmetry $UK$, not $A$:
for unitary $U$, $(UK)^2=UU^{*}=I$ exactly when $U^{\mathsf T}=U$.
A member $A$ need be neither unitary nor symmetric. Equivalently,
$A$ admits a commuting antiunitary involution; the standard
description ``unitarily real'' means that a unitary change of basis
makes $A$ real. The equivalence and its finite membership test are developed in \cref{sec:antiunitary-branch}.
\end{definition}

\section{The complete hierarchy}
\label{sec:hierarchy}
\begin{figure}[!htbp]
\centering
\definecolor{ink}{HTML}{162E42}%
\definecolor{faint}{HTML}{425E70}%
\definecolor{rulegray}{HTML}{CEDEE3}%
\definecolor{edge}{HTML}{405D70}%
\definecolor{main}{HTML}{245884}%
\definecolor{mainbg}{HTML}{EAF3FB}%
\definecolor{transp}{HTML}{864325}%
\definecolor{transpbg}{HTML}{FFF0DF}%
\definecolor{adj}{HTML}{316557}%
\definecolor{adjbg}{HTML}{EAF5EF}%
\definecolor{anti}{HTML}{7C3C61}%
\definecolor{antibg}{HTML}{FCECF3}%
\definecolor{realc}{HTML}{85520E}%
\definecolor{realcbg}{HTML}{FFF4D6}%
% The last argument is the inclusive depth on the branch of this node.
\newcommand{\setnode}[6]{%
 \node[cell,draw=#5,fill=#5bg] (#1) at #2
   {{\large\color{#5}$#3$}\\[.7pt]{\scriptsize\sffamily #4}};
 \if\relax\detokenize{#6}\relax\else
   \node[anchor=center,inner sep=0pt,outer sep=0pt,text=#5,font=\footnotesize]
     at ([xshift=-2.45mm,yshift=-2.45mm]#1.north east)
     {$\codeslot{#6}$};
 \fi}
\begin{tikzpicture}[x=.39mm,y=.77mm,
 cell/.style={text=ink,rounded corners=1.4mm,minimum height=12.6mm,
   minimum width=19.3mm,inner xsep=.6mm,inner ysep=.85mm,
   align=center,line width=.67pt},
 link/.style={-{Latex[length=1.65mm,width=1.3mm]},draw=edge,
   line width=.63pt,shorten <=.27mm,shorten >=.27mm}]
% Main sequence
\setnode{c}{(0,156)}{\mathcal C}{$\chi_A\in\mathbb R[t]$}{main}{}
\setnode{g}{(0,130)}{\mathcal G}{$A^\dagger\eta=\eta A$}{main}{0}
\setnode{r}{(0,104)}{\mathcal R}{Real spectrum}{main}{1}
\setnode{n}{(0,78)}{\mathcal N_0}{$\eta A\succeq0$}{main}{2}
\setnode{q}{(0,52)}{\mathcal Q}{$\eta>0$}{main}{3}
\setnode{d}{(0,26)}{\mathcal Q_{\mathrm D}}{Diag. $D>0$}{main}{4}
\setnode{h}{(0,0)}{\mathcal H}{Hermitian}{main}{5}
\setnode{sr}{(0,-26)}{\mathcal S_{\mathbb R}}{Real sym.}{main}{6}
% The two diamonds have equal widths, heights and arrow offsets.
\setnode{vt}{(-145,104)}{\mathcal V_{\mathsf T}}{UET}{transp}{1}
\setnode{vs}{(-116,52)}{\mathcal V_{\mathrm S}}{UECSM}{transp}{S}
\setnode{vo}{(-174,52)}{\mathcal V_{\mathrm O}}{Real $V$}{transp}{O}
\setnode{sc}{(-145,0)}{\mathcal S_{\mathbb C}}{Complex sym.}{transp}{3}
\setnode{j}{(-58,104)}{\mathcal J}{$AU=UA^\dagger$}{adj}{1}
\setnode{jo}{(-58,78)}{\mathcal J_{\mathrm O}}{Orthogonal}{adj}{2}
\setnode{js}{(-58,52)}{\mathcal J_{\mathrm S}}{$U^{\mathsf T}=U$}{adj}{3}
% The antiunitary pair is symmetric about the vertical line x = 87.
\setnode{u}{(87,104)}{\mathcal U_*}{$AU=UA^*$}{anti}{1}
\setnode{us}{(58,52)}{\mathcal U_{\mathrm S}}{$U^{\mathsf T}=U$}{anti}{S}
\setnode{uo}{(116,52)}{\mathcal U_{\mathrm O}}{Real $U$}{anti}{O}
\setnode{er}{(174,104)}{\mathcal E_{\mathbb R}}{$AS=SA^*$}{realc}{1}
\setnode{pt}{(174,52)}{\mathcal{PT}}{$\mathcal P^2=I$}{realc}{2}
\setnode{pto}{(87,0)}{\mathcal{PT}_{\mathrm O}}{Orthogonal}{realc}{3}
% Arrows always point from a subclass to a superclass.
\foreach \x/\y in {sr/h,h/d,d/q,q/n,n/r,r/g,g/c,js/jo,jo/j,pt/er}
  \draw[link] (\x.north)--(\y.south);
\draw[link] (sr.west)--(sc.south east);
\draw[link] (h.west)--(vs.south east);
\draw[link] (h.north west)--(js.south);
\draw[link] (j.north)--(g.south west);
\draw[link] (u.north west)--(g.south east);
\draw[link] (er.north west)--(g.east);
\draw[link] (sr.east)--(pto.south west);
\draw[link] (h.north east)--([xshift=-5.07mm]us.south);
\draw[link] (uo.north east)--([xshift=-3.90mm]er.south);
\draw[link] (pto.east)--(pt.south);
% Matching upper and lower arms of both diamonds.
\draw[link] (vs.north)--([xshift=4.29mm]vt.south);
\draw[link] (vo.north)--([xshift=-4.29mm]vt.south);
\draw[link] ([xshift=4.29mm]sc.north)--(vs.south);
\draw[link] ([xshift=-4.29mm]sc.north)--(vo.south);
\draw[link] (us.north)--([xshift=-4.29mm]u.south);
\draw[link] (uo.north)--([xshift=4.29mm]u.south);
\draw[link] ([xshift=-4.29mm]pto.north)--(us.south);
\draw[link] ([xshift=4.29mm]pto.north)--(uo.south);
\end{tikzpicture}
\caption{The twenty-one classes in fixed coordinates. Arrows
point from subclasses to superclasses. The witness may change
along a path. For $n\geq8$ the arrows are exactly the covers
in \cref{main:order}. The columns run from left to right as
$v,j,s,u,e$, with code order $(s,e,j,u\mid v)$. Squares and
circles mark the symmetric and real orthogonal arms. The main
sequence starts at $s=0$ in $\GG$. At the other end, $s=6$
is equivalent to $s\geq5$ and $v=3$.}
\label{fig:hierarchy}
\medskip
\begin{minipage}{\linewidth}
The adjoint branch forms a chain because a symmetric unitary
witness for the adjoint equation guarantees a real orthogonal
one. The analogous restrictions become incomparable at size
four for antiunitary symmetry and at size eight for transpose
symmetry. This accounts for the two diamonds in the diagram
(\cref{prop:intertwiner-asymmetry,prop:diamond-U,prop:diamond-V}).
\end{minipage}
\end{figure}
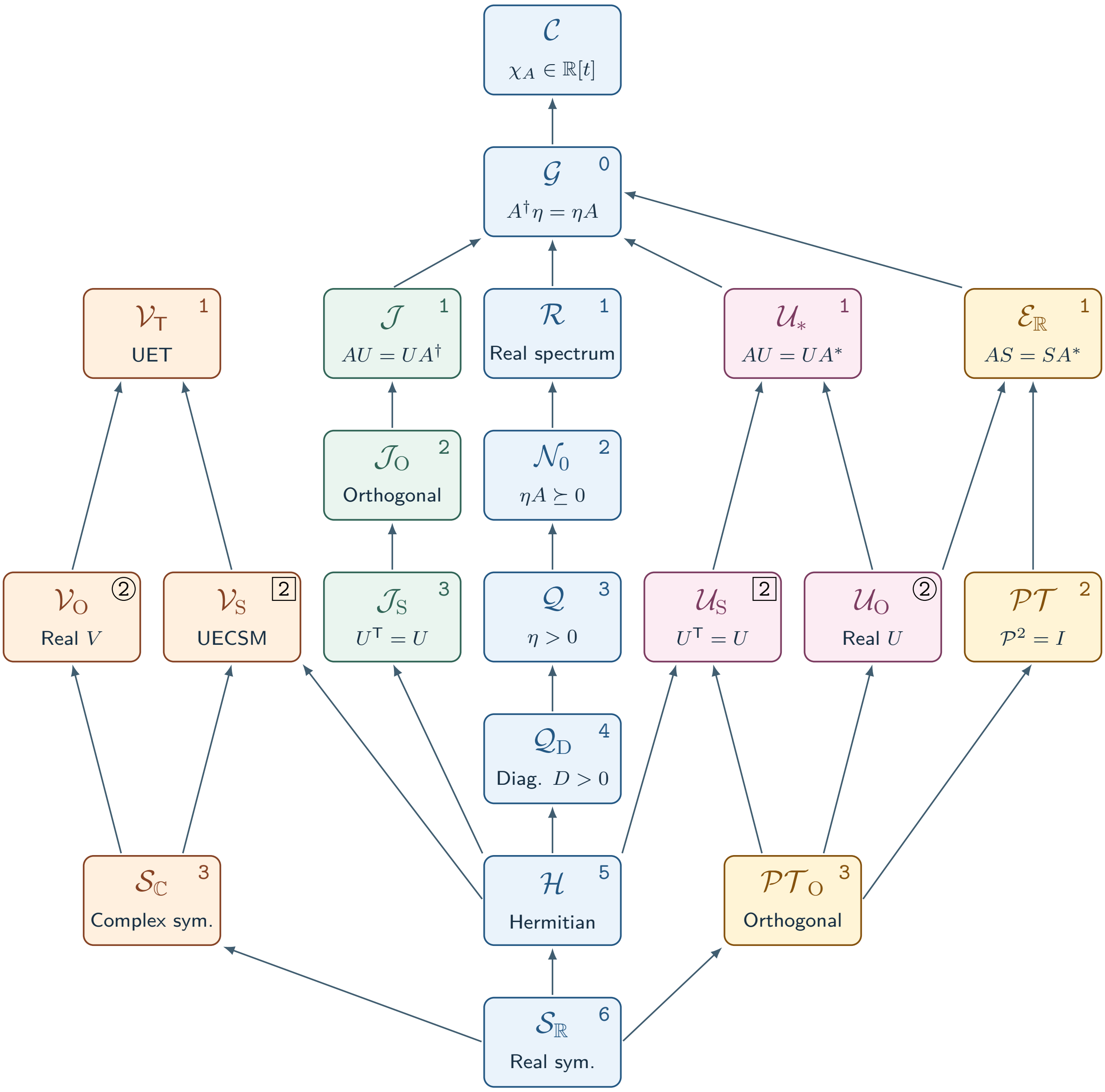

Each arrow in \cref{fig:hierarchy} points from a subclass to a
superclass. The central column strengthens the spectral condition
one step at a time. Three branches below $\GG$ restrict the
witnesses for real conjugation, adjoint and antiunitary symmetry.
The transpose branch has a separate upper class $\VT$. For
example, $\mathrm i I$ belongs to all four transpose classes and
lies outside $\CC$.

\begin{mainthm}[Classification and inclusion order]\label{main:order}
For the twenty-one classes in \cref{def:hierarchy-classes}, let
$X\preccurlyeq_n Y$ mean that every matrix of size $n$ in $X$
belongs to $Y$. When $n\geq8$, the classes are distinct and
\[
 X\preccurlyeq_n Y\quad\Longleftrightarrow\quad
 \text{a directed path leads from $X$ to $Y$ in \cref{fig:hierarchy}},
\]
allowing a path of length zero. The $28$ arrows are exactly the
cover relations. Of the $210$ unordered pairs, $83$ are strictly
nested and $127$ are incomparable.

For $2\leq n\leq7$, add just the relations in the appropriate row
before taking the transitive closure. An equality permits travel
in both directions.
\[
\begin{array}{c@{\qquad}l}
 n &\text{Additional relations}\\\hline
 2 &\CC=\GG=\mathcal J=\UA=\US,\qquad \VT=\VS=M_2(\C),\\
   &\QQ\subseteq\PP,\qquad \HH\subseteq\PTO,\qquad\HH\subseteq\VO\\[2pt]
 3 &\CC=\GG,\qquad \UA=\US,\qquad\VT=\VS,\qquad
       \mathcal J\subseteq\US\cap\VS\\[2pt]
 4\text{--}7 &\VT=\VS
\end{array}
\]
At $n=1$ the four transpose classes consist of all complex
scalars and the other seventeen classes consist of the real scalars.
\end{mainthm}

\noindent
\Cref{thm:hierarchy-complete} proves the implications and uses
sixteen explicit matrices to rule out every further one.
\Cref{fig:separation-map} gives the first counterexample size
for each failed inclusion. At each size we need only a sublist,
extending smaller matrices by real
scalar blocks. \Cref{thm:optimal-separation} proves that the
minimum is one at $n=1$, eight at $n=3$ and nine at every other
size. Sixteen is also the least number of base matrices that work
across all sizes. Within this collection the minimum sublist for
each size is unique by \cref{cor:optimal-unique}. These results are
independent of the enumeration of intersections.

\FloatBarrier

\subsection{How to certify completeness}
\label{sec:how-separate}
For a class $X$ let $F_n(X)$ be the labels reachable from $X$
after the size-dependent additions in \cref{main:order}. For a matrix
$A$ let $M(A)$ consist of the labels whose tests it passes. For
any finite list $A_1,\ldots,A_k$ in $X$, the implications yield
\[
 F_n(X)\ \subseteq\ \{Y:X\subseteq Y\}\
       \subseteq\ M(A_1)\cap\cdots\cap M(A_k).
\]
When the outer sets agree, the list rules out every additional
inclusion from $X$. The same matrix can serve several starting
classes. \Cref{tab:optimal-separators,tab:optimal-sublists}
give one collection $B_1,\ldots,B_{16}$ and the sublist used
in each size.

For example, take $X=\PP$ at size three. Two members of the
eight-matrix sublist suffice. With a real scalar adjoined to
the first, they are
\[
 B_8^{(3)}=\mathrm i\begin{pmatrix}0&2\\1&0\end{pmatrix}\oplus[100],
 \qquad B_{12}=\mathrm i
 \begin{pmatrix}0&2&3\\-1&0&3\\-1&-2&0\end{pmatrix}.
\]
Real parities are $\diag(1,-1,1)$ and
$\frac15\begin{psmallmatrix}5&0&0\\0&1&-6\\0&-4&-1\end{psmallmatrix}$,
respectively. The leading block of $B_8^{(3)}$ squares to $-2I_2$,
excluding $\RR$. For $B_{12}$ the traces
\[
 \tr(B_{12}^2B_{12}^\dagger)=2\mathrm i,\qquad
 \tr([B_{12},B_{12}^\dagger]^3)=432
\]
exclude $\mathcal J,\UA$ and $\VT$ by the calculations in
\cref{sec:hierarchy-completeness}. Together these exclusions leave
exactly $\PP,\EE,\GG,\CC$, the four labels reached from $\PP$.
\Cref{cor:single-separator,cor:PT-separation-cost} show that
a single matrix suffices for $\PP$ alone and explain why it
cannot occur in any optimal family of eight.

\subsection{The main sequence and the four branches}

We collect the paths in \cref{fig:hierarchy} by branch, together
with the spectral and intersection identities at their endpoints.
\begin{theorem}[Inclusions along the five coordinates]\label{thm:hierarchy}
The main sequence is
\begin{equation}
 \RSym\subseteq\HH\subseteq\QD\subseteq\QQ
 \subseteq\Nzero\subseteq\RR\subseteq\GG\subseteq\CC.
 \label{eq:hierarchy}
\end{equation}
Within $\RR$, diagonalizability selects exactly $\QQ$.
Three branches descend from $\GG$,
\begin{align}
 \text{Real conjugation}\quad&\RSym\subseteq\PTO\subseteq\PP\subseteq\EE\subseteq\GG,
 \label{eq:hierarchy-conjugation-branch}\\
 \text{Adjoint}\quad&\HH\subseteq\JS\subseteq\JO\subseteq\mathcal J\subseteq\GG,
 \label{eq:hierarchy-adjoint-branch}\\
 \text{Antiunitary}\quad&\HH\cup\PTO\subseteq\US\subseteq\UA\subseteq\GG,
 \label{eq:hierarchy-antiunitary-branch}\\
 &\PTO\subseteq\UO\subseteq\EE\cap\UA.
 \label{eq:hierarchy-real-antiunitary}
\end{align}
The transpose branch has its own upper class,
\begin{equation}
 \HH\cup\CSym\subseteq\VS\subseteq\VT,\qquad
 \CSym\subseteq\VO\subseteq\VT.
 \label{eq:hierarchy-transpose}
\end{equation}
At the lower end we have
\begin{equation}
 \RSym=\HH\cap\CSym,\qquad
 \RSym\subseteq\HH\cap\PTO\subseteq\QQ\cap\PTO.
 \label{eq:real-symmetric-hierarchy}
\end{equation}
Thus every real-symmetric matrix has orthogonal-parity PT symmetry,
real spectrum and a complete eigenbasis.
\end{theorem}

The inclusion proofs are given in \cref{chap:classification}. The broad metric and
antilinear characterizations are established in
\cite{MostafII,MostafIII,MostafJordan}. The conventional/generalized parity
distinction is developed in \cite{Deng}.
For \eqref{eq:real-symmetric-hierarchy}, a real-symmetric matrix is
Hermitian and satisfies $A\mathcal{P}=\mathcal{P}A^{*}$ with $\mathcal{P}=I$; the real spectral
theorem gives a complete eigenbasis and real spectrum.
The identity $\RSym=\HH\cap\CSym$ follows directly from the adjoint
and transpose definitions.

\Cref{prop:metric-refinements} collects the strict inclusions
from $\RR$ to $\RSym$ and gives a witness for each step. The parallel arrows in the transpose
and antiunitary branches and the single chain on the adjoint branch
are explained in \cref{sec:intertwiner-comparison,sec:skew-families}.
The skew-symmetric witness classes $\Uskew,\Vskew,\Jskew$ are
placed relative to these branches in \cref{sec:skew-families}.
\Cref{sec:other-related-families} locates the centrohermitian,
perhermitian, totally nonnegative, anti-PT and pseudo-unitary families.
Arrows alone imply neither a covering union nor equality with an
intersection. \Cref{tab:junction-map} answers all eleven questions
arising from multiple incoming or multiple outgoing arrows.

The orthogonal-adjoint-similar class $\JO$ overlaps $\QQ$, $\RR$, and $\PP$,
but neither contains nor is contained in any of these classes for
$n\geq2$. Here ``incomparable'' means that neither class contains the other. The two can still overlap.
The PT-symmetric class also intersects both spectral classes:
$\QQ\subseteq\PP$ for $n=2$, while for $n\geq3$ neither
contains the other. Its overlap with $\RR$ has no containment in
either direction for $n\geq2$. The three branches below $\GG$ are developed in
\cref{sec:real-conjugation-branch,sec:orthogonal-adjoint-branch,sec:antiunitary-branch}.
The transpose inclusions follow from \cref{sec:intertwiner-comparison,sec:skew-families}.

In particular the quasi-Hermitian region $\EE\cap\QQ$ need not have
a real involutory parity and therefore need not be unbroken PT.
Its sharp thresholds are established in \cref{sec:ER-intersections}.
Real-symmetric matrices always lie in the shared unbroken
orthogonal-PT region. Their nontrivial parity choices are constructed
in \cref{sec:Hermitian-real-symmetric}.

\section{PT conventions and the orthogonal-parity subclass}
\label{sec:PT-conventions}
Throughout this volume, \emph{PT symmetry} means membership in $\PP$.
Time reversal is the fixed coordinate conjugation $\mathcal T=K$.
We require a complex-linear parity $\mathcal P$ with real entries
such that $\mathcal P^2=I$ and $[A,\mathcal P\mathcal T]=0$.
Equivalently, we can impose the reality condition by commutation
with $\mathcal T$, since
\begin{equation}
 [\mathcal{P},\mathcal{T}]=0\iff \mathcal{P}=\mathcal{P}^{*},\qquad
 [A,\mathcal{P}\mathcal{T}]=0\iff A\mathcal{P}=\mathcal{P}A^{*}.
 \label{eq:PT-convention}
\end{equation}
No symmetry or orthogonality of $\mathcal P$ is assumed in $\PP$.
This is the real-parity convention of \cite[Sec.~II]{Deng}.
The existential classes permit all parity signatures, including $\mathcal{P}=\pm I$.
A prescribed physical parity defines a smaller fixed-structure family.

The orthogonal-parity subclass is
\begin{equation}
 \PTO=\{A:\exists \mathcal{P}\in M_n(\R),\
 \mathcal{P}^2=I,\ \mathcal{P}^{\mathsf{T}}\mathcal{P}=I,\ A\mathcal{P}=\mathcal{P}A^{*}\}\subseteq\PP.
 \label{eq:PT-orthogonal-class}
\end{equation}
For a real involution, orthogonality is equivalent to $\mathcal{P}=\mathcal{P}^{\mathsf{T}}$.
Consequently $\mathcal{P}K$ is antiunitary in this subclass; in the larger class
$\PP$ it need only be antilinear. Its block description under real
orthogonal changes of basis is developed in \cref{sec:PT-orthogonal}.
This differs from $\JO$, which uses the adjoint relation $AO=OA^\dagger$
and does not require its orthogonal implementer to be an involution.

We reserve \emph{unbroken PT symmetry} for PT symmetry with
\emph{entirely real spectrum and a complete eigenbasis}. Thus its class
is $\PP\cap\QQ$, rather than the possibly defective sector $\PP\cap\RR$.
For orthogonal parity the corresponding class is $\PTO\cap\QQ$.
When discussing other authors' terminology, we state their conventions
explicitly; generalized PT for a general antilinear involution refers
instead to $\GG$.

\section{Fixed structures versus existential structures}
\label{sec:fixed-structures}
For a prescribed admissible $S_0$, the class $\{A:AS_0=S_0A^*\}$
can be strictly smaller than the union over all admissible $S$.
Likewise, prescribing a metric $\eta_0$ fixes the possibly indefinite
inner product in which a matrix must be self-adjoint. Membership alone
does not identify a preassigned physical parity or time reversal.

For a continuous family $A(t)$ on a parameter space $X$, keep the
basis and $K$ fixed. A commuting antilinear symmetry at $t$ is
$S(t)K$ with $S(t)\in\GL(n,\C)$ and
\[
 A(t)S(t)=S(t)A(t)^* .
\]
A \emph{fixed} witness is a single $S_0$ that works for every $t$.
We may determine $S_0$ from the family itself.
A \emph{continuous} witness is a continuous choice $t\mapsto S(t)$
on all of $X$. On a torus this requires periodicity in each angular
coordinate. A \emph{pointwise} witness need only exist separately
at each $t$, with no regularity required. Thus
\[
 \text{fixed witness}\ \Longrightarrow\
 \text{continuous witness}\ \Longrightarrow\
 \text{pointwise witnesses}.
\]
A constant choice is continuous. Evaluating a continuous choice at
each point gives the second implication. Keeping a symmetry fixed
under perturbations is stronger than testing the perturbed matrices
separately. \Cref{prop:family-witnesses} in \cref{sec:chern-insulator}
separates all three requirements for $2\times2$ matrices.

\Needspace{18\baselineskip}
\section{Which properties survive which transformations?}
The permitted changes of basis differ along the main sequence and
between the branches.
\begin{center}\small
\begin{tabular}{@{}lll@{}}\toprule
Chain & Classes & Preserved by\\\midrule
Main sequence & $\CC,\GG,\RR,\Nzero,\QQ$ & arbitrary complex similarity\\
 & $\QD$ & diagonal similarities and permutations\\
 & $\HH$ & unitary similarity\\
 & $\RSym$ & real orthogonal similarity\\
Real conjugation branch & $\EE,\PP$ & real similarity, which keeps $K$ fixed\\
 & $\PTO$ & real orthogonal similarity\\
Adjoint branch & $\mathcal J$ & unitary similarity\\
 & $\JO,\JS$ & real orthogonal similarity\\
Antiunitary branch & $\UA,\US$ & unitary similarity\\
 & $\UO$ & real orthogonal similarity\\
Transpose branch & $\VT,\VS$ & unitary similarity\\
 & $\VO$ & real orthogonal similarity\\
 & $\CSym$ & complex orthogonal similarity\\\bottomrule
\end{tabular}
\end{center}
The table lists natural transformations preserving each class; it is
not a classification of all maps that preserve a particular matrix.
The five classes in the first row are invariant under arbitrary complex similarity
in every dimension. Further invariances arise in small sizes. At $n=2$,
$\mathcal J=\UA=\US=\GG$ and $\VT=\VS=M_2(\C)$, so all five of
these branch classes are similarity-invariant. At $n=1$ every similarity
acts trivially. See \cref{thm:hierarchy-complete} for the dimension-dependent equalities.
These qualifications are essential when the word ``classification'' is used.

\paragraph{The same generator in a parametric amplifier.}\label{phys:amplifier}
Wang and Clerk \cite[Sec.~II.B]{WangClerk} relate the optical dimer
to a single bosonic mode with $[a,a^\dagger]=1$. Take unit detuning
and absorb the pump phase into $a$. The rotating-frame Hamiltonian is
\[
 \widehat H_\gamma=a^\dagger a+
       \frac{\gamma}{2}\bigl((a^\dagger)^2+a^2\bigr),\qquad \gamma\in\R .
\]
Since $[a,(a^\dagger)^2]=2a^\dagger$, the first Heisenberg equation
is $\mathrm i\dot a=[a,\widehat H_\gamma]=a+\gamma a^\dagger$.
Taking its adjoint supplies the second row, including the minus sign,
\begin{equation}
 \mathrm i\frac{\mathrm{d}}{\mathrm{d}t}\begin{pmatrix}a\\a^\dagger\end{pmatrix}
   =B_\gamma\begin{pmatrix}a\\a^\dagger\end{pmatrix},\qquad
 B_\gamma=\begin{pmatrix}1&\gamma\\-\gamma&-1\end{pmatrix}.
 \label{eq:amplifier}
\end{equation}
Although $\widehat H_\gamma$ is Hermitian, $B_\gamma$ is
non-Hermitian for $\gamma\ne0$. Put
\[
 U=\frac1{\sqrt2}\begin{pmatrix}1&1\\\mathrm i&-\mathrm i\end{pmatrix},
 \qquad Z=\diag(1,-1),\qquad
 \sigma_y=\begin{pmatrix}0&-\mathrm i\\\mathrm i&0\end{pmatrix}.
\]
Direct multiplication gives $U\mathcal P U^\dagger=Z$ and $UZU^\dagger=\sigma_y$.
Thus $U A_\gamma U^\dagger=Z+\mathrm i\gamma\sigma_y=B_\gamma$.
This correspondence concerns the two generator matrices. The entries
$a,a^\dagger$ are adjoints of each other, whereas the waveguide inputs
can be chosen independently.

To track the three witnesses, write $B=UAU^\dagger$. Then
$B^\dagger=UA^\dagger U^\dagger$, while $B^*=U^*A^*U^{\mathsf T}$
and $B^{\mathsf T}=U^*A^{\mathsf T}U^{\mathsf T}$. Multiplying
each intertwining equation on the left by $U$ and using
$U^{\mathsf T}U^*=I$ gives
\[
 \begin{aligned}
 AS=SA^* &\ \Longrightarrow\ B(USU^{\mathsf T})=(USU^{\mathsf T})B^*,\\
 AS=SA^\dagger &\ \Longrightarrow\ B(USU^\dagger)=(USU^\dagger)B^\dagger,\\
 A=A^{\mathsf T} &\ \Longrightarrow\ B(UU^{\mathsf T})=(UU^{\mathsf T})B^{\mathsf T}.
 \end{aligned}
\]
For \eqref{eq:gamma-model}, the exchange $S=\mathcal P$ gives $U\mathcal P U^{\mathsf T}=I$
in the first equation and $U\mathcal P U^\dagger=Z$ in the second. In the
third, $UU^{\mathsf T}=Z$. Thus $B_\gamma$ is real and
$B_\gamma Z=ZB_\gamma^\dagger=ZB_\gamma^{\mathsf T}$ even when
$B_\gamma^{\mathsf T}\ne B_\gamma$.
We return to the energy form in \cref{sec:Nzero-test}.

\begin{caution}[Boundary cases and equal dimensions]
The sets above need not be smooth manifolds at repeated eigenvalues or
enhanced symmetries. A parameter count measures the maximal real
semialgebraic dimension of a class at fixed $n$, as specified in
\cref{sec:parameters}. A minimum size gives the least $n$ at which
a specified pattern of memberships occurs.
Equal dimensions do not imply equality of sets. Also $\GG=\CC$ for $n\leq3$:
a mismatched nonreal conjugate Jordan pair needs at least four dimensions.
For $n\geq4$, the inclusion $\GG\subseteq\CC$ is strict.
\end{caution}

\section{Intersections and exact membership patterns}
\label{sec:simultaneous-intro}
The order settles every implication between two classes. It also
constrains the possible intersections. The distinction is already
visible in the two diamonds. The first matrices in
$\UA\setminus\US$ occur at size four. Those in
$\VT\setminus\VS$ first occur at eight. A single matrix in
both differences requires size ten by \cref{thm:gi-uv-full}.

A \emph{positive intersection} requires membership in a nonempty
selection of the classes and leaves all other tests open. An
\emph{exact pattern} specifies every test, including those that fail.
Positive intersections can overlap. Exact patterns partition the
matrix space.

\Needspace{12\baselineskip}
\begin{mainthm}[Intersections and first dimensions]\label{main:patterns}
The number of distinct positive intersections stabilizes at $586$
in dimension eight. There are $587$ realizable exact patterns
across all dimensions, of which $575$ lie in $\GG$ and $12$ lie
outside it. All occur together precisely for $n\geq16$.

For each pattern $w$ there is a minimum size $m(w)$, attained
by a matrix with that pattern. The same pattern occurs at every
larger size. Consequently a Boolean combination of the twenty-one
tests is attainable at size $n$ exactly when it admits a pattern
with $m(w)\leq n$.
\end{mainthm}

\noindent
\Cref{thm:stable-587,thm:final-minima,cor:full-all-sizes,thm:positive-586,cor:catalogue-projection-rule}
give the proofs. At size two, for example, the $43$ exact
patterns already distinguish $57$ positive intersections. Each
positive intersection is the union of the exact patterns that pass
its prescribed tests. Distinct unions may share a pattern.
\Cref{fig:catalogue-growth} compares the two counts below and
shows when each stabilizes.

\begin{center}\small
\setlength{\tabcolsep}{4.7pt}
\begin{tabular}{@{}lrrrrrrrr@{}}
\toprule
$n$ &1&2&3&4&5&6&7&8\\\midrule
Exact patterns&2&43&110&182&187&242&242&453\\
Positive intersections&2&57&124&201&201&250&250&586\\\midrule
$n$ &9&10&11&12&13&14&15&$\geq16$\\\midrule
Exact patterns&454&524&525&565&565&581&581&587\\
Positive intersections&586&586&586&586&586&586&586&586\\\bottomrule
\end{tabular}
\end{center}

The classification of individual classes can be read using
\cref{main:order} and the defining equations alone. For the
intersections we need a concise way to specify a matrix that
passes some tests and fails others. The five coordinates below
encode exactly this information.

\section{Branch-location codes, exact depths, and witness identifiers}
\label{sec:witness-code-convention}

\subsection{Five coordinates for the twenty-one classes}
\label{sec:full-hierarchy-code}
For $A\in\GG$ write the full code in the order
\[
 (s,e,j,u\mid v)
 =(\text{main sequence},\text{real conjugation},\text{adjoint},
     \text{antiunitary}\mid\text{transpose}).
\]
The divider separates the four coordinates rooted in $\GG$ from
the transpose branch, which also contains matrices outside $\GG$.
An exact code specifies all twenty-one memberships in
\cref{def:hierarchy-classes}. We first describe the exact values,
then explain how to select an entire class with the same symbols.

\paragraph{The three chains.}
Each of $s,e,j$ is the largest depth reached in its column.
The adjoint refinements form a chain because
$\JS\subseteq\JO$ by \cref{prop:intertwiner-asymmetry}.
\begin{center}\small
\begin{tabular}{@{}cccc@{}}
\toprule
Depth & Main sequence $s$ & Real conjugation $e$ & Adjoint $j$\\
\midrule
0 & $\GG$ & $\GG$ & $\GG$\\
1 & $\RR$ & $\EE$ & $\mathcal J$\\
2 & $\Nzero$ & $\PP$ & $\JO$\\
3 & $\QQ$ & $\PTO$ & $\JS$\\
4 & $\QD$ & --- & ---\\
5 & $\HH$ & --- & ---\\
6 & $\RSym$ & --- & ---\\
\bottomrule
\end{tabular}
\end{center}
For example, $s=2$ means $\Nzero\setminus\QQ$, and $s=3$
means $\QQ\setminus\QD$. The coordinate $e$ includes orthogonal
parity at depth $3$, so the antiunitary coordinate need not
encode that endpoint a second time.

\paragraph{The two diamonds.}
Depth $1$ denotes the parent. At depth $2$ a square records a
symmetric unitary witness and a circle records a real orthogonal
witness. The two frames together record both memberships. The two
witnesses may differ. \Cref{sec:diamond-intersections}
determines when the two tests can share a witness and gives the first
size of each region. The table gives the exact meanings, with
complements understood in $M_n(\C)$ and the $u$ column used
inside $\GG$.
\begin{center}\small
\renewcommand{\arraystretch}{1.38}
\begin{tabular}{@{}cclcl@{}}
\toprule
 & $u$ & Antiunitary condition & $v$ & Transpose condition\\
\midrule
Outside parent & $\bcode0$ & $A\notin\UA$ & $\varnothing$ & $A\notin\VT$\\
Parent only & $\bcode1$ & $\UA\setminus(\US\cup\UO)$
 & $\bcode1$ & $\VT\setminus(\VS\cup\VO)$\\
Symmetric only & $\sqdepth$ & $\US\setminus\UO$
 & $\sqdepth$ & $\VS\setminus\VO$\\
Orthogonal only & $\cirdepth$ & $\UO\setminus\US$
 & $\cirdepth$ & $\VO\setminus\VS$\\
Both & $\bothdepth$ & $\US\cap\UO$
 & $\bothdepth$ & $(\VS\cap\VO)\setminus\CSym$\\
Complex symmetric & --- & --- & $\bcode3$ & $\CSym$\\
\bottomrule
\end{tabular}
\end{center}
The transpose branch starts at $\VT$ with digit $1$. There is
no digit $0$ on this branch. The symbol $\varnothing$ records
failure of the parent test. It is a separate outcome, outside
the branch. An unspecified coordinate is written $\cdot$.

At the end of the real conjugation branch, $e=3$ implies
$u=\bothdepth$, while the converse fails. On the transpose branch,
$v=3$ records $A^{\mathsf T}=A$. At the foot of the main sequence
we give real symmetry its own digit, $6$. Since $\RSym=\HH\cap\CSym$,
\begin{equation}
 \boxed{s=6\quad\Longleftrightarrow\quad A\in\RSym
 \quad\Longleftrightarrow\quad s\geq5\ \text{and}\ v=3.}
 \label{eq:code21-real-symmetric}
\end{equation}
Here $5$ selects the entire Hermitian class when used inclusively.
Exact depth $s=5$ means $\HH\setminus\RSym$ and hence $v\ne3$.
The identity has exact code $\wcode{633B|3}$.

\paragraph{Inclusive selectors and exact positions.}
In a compact code a plain digit includes all deeper locations.
An underline fixes the numerical depth. At depth $2$ on either
diamond the frame specifies which subclass is required. With
an underline it specifies the exact combination of memberships.
The values in the preceding tables and in coordinate equations
are exact without an underline.

\paragraph{An unframed two selects the union.}
In the $u$ or $v$ slot, $\bcode2$ requires at least one of the
two subclasses and allows both. Its underlined form $\ecode2$
fixes depth two and leaves open which of the two subclasses
contain the matrix. Thus
\[
 \begin{array}{c|cc}
 \text{Selector} & u & v\\ \hline
 \bcode2 & \US\cup\UO & \VS\cup\VO\\[2pt]
 \ecode2 & \US\cup\UO & (\VS\cup\VO)\setminus\CSym
 \end{array}
\]
The two selectors coincide on $u$ because that coordinate ends
at depth two. Orthogonal parity is recorded separately by $e=3$.
On $v$, complex symmetry gives depth three and satisfies the
inclusive selector only. The following table shows how the
unframed and framed selectors apply to the transpose branch.
\[
 \begin{array}{c|c|c}
 \text{Selector in }v & \text{Required set} & \text{Allowed exact values of }v\\ \hline
 \bcode1 & \VT & 1,\ \sqdepth,\ \cirdepth,\ \bothdepth,\ 3\\[3pt]
 \bcode2 & \VS\cup\VO & \sqdepth,\ \cirdepth,\ \bothdepth,\ 3\\[3pt]
 \ecode2 & (\VS\cup\VO)\setminus\CSym & \sqdepth,\ \cirdepth,\ \bothdepth\\[3pt]
 \sqdepth & \VS & \sqdepth,\ \bothdepth,\ 3\\[3pt]
 \cirdepth & \VO & \cirdepth,\ \bothdepth,\ 3\\[3pt]
 \bothdepth & \VS\cap\VO & \bothdepth,\ 3\\[3pt]
 \underline{\bothdepth} & (\VS\cap\VO)\setminus\CSym & \bothdepth
 \end{array}
\]
For example, $(\bcode{0002}\mid\bcode2)$ requires at least one
subclass on each diamond. The identity $I_n$ satisfies this
selector and fails $(\bcode{0002}\mid\ecode2)$ because $v=3$.
Both selectors include $A_{t=1}$ and $A_{t=2}$ from
\cref{ex:fullcode-At}.
To identify a single exact position at depth two, use an
underlined square, circle or double frame.

A plain $0$ in any of the first four slots imposes no further
condition inside $\GG$. The separate symbol $\varnothing$
always asserts $A\notin\VT$. For instance,
\[
 \begin{aligned}
  (\bcode{0000}\mid\cdot)&\ \longleftrightarrow\ \GG,\\
  (\bcode{0000}\mid\bcode1)&\ \longleftrightarrow\ \GG\cap\VT,\\
  (\bcode{0000}\mid\varnothing)&\ \longleftrightarrow\ \GG\setminus\VT .
 \end{aligned}
\]
The last case occurs already at size three. For the real weighted
shift $E_{12}+2E_{23}$ the exact position is
$\fullpos{130}{\bothdepth}{\varnothing}$, as verified in
\cref{ex:short-orbit-words}.

\paragraph{Outside $\GG$.}
The entire left side is replaced by one of the two disjoint
ambient sets
\[
  (\CC\setminus\GG\mid v),\qquad
  (M_n(\C)\setminus\CC\mid v).
\]
All descendants of $\GG$ are then absent, and the same transpose
test still applies. For example, $\mathrm i I_n$ has the second
ambient location and $v=3$. In particular, being outside $\GG$
does not entail being outside $\VT$.

\subsection{Reading regions and witnesses in the five-digit system}
\label{sec:five-code-selections}

\paragraph{A first code.}
Read a matrix in $\GG$ in the order $(s,e,j,u\mid v)$, using
the corner digits in \cref{fig:hierarchy}. The first three slots
give the deepest levels reached on the main sequence, real
conjugation branch and adjoint branch. A square or a circle on
either remaining branch marks the symmetric unitary or real
orthogonal test, respectively. Both frames mean both tests hold.
For example,
\[
 A=\begin{pmatrix}1&\mathrm i\\-\mathrm i&2\end{pmatrix},
 \qquad D=\diag(1,-1),\qquad A\longmapsto\wcode{533B|B}.
\]
The underline fixes the entire position. Since $A$ is Hermitian
with a nonreal entry, $s=5$. The real orthogonal involution $D$
satisfies $AD=DA^*=DA^{\mathsf T}$, so $e=3$ and both tests on
each diamond hold. The adjoint witness $I$ gives $j=3$.
The transpose branch stops at the double frame because
$A^{\mathsf T}\ne A$. \Cref{fig:code-hierarchy} marks the last
level reached in each coordinate and the two classes missed by $A$.

% Worked example for the five exact coordinates. The layout and the
% 28 implications agree with Fig. 1.1, including the independent V parent.
\begin{figure}[!htbp]
\centering
\definecolor{codeink}{HTML}{162E42}%
\definecolor{codeedge}{HTML}{405D70}%
\definecolor{codes}{HTML}{245884}%
\definecolor{codee}{HTML}{85520E}%
\definecolor{codej}{HTML}{316557}%
\definecolor{codeu}{HTML}{7C3C61}%
\definecolor{codev}{HTML}{864325}%
\begin{tikzpicture}[x=1cm,y=1cm,
 box/.style={rounded corners=1mm,minimum width=12.8mm,
   minimum height=6.6mm,inner sep=.4mm,line width=.6pt},
 abovelevel/.style={box,draw=#1!65,fill=#1!7,text=#1},
 lastlevel/.style={box,draw=#1,fill=#1,text=white},
 missed/.style={box,draw=codeedge,text=codeedge,
   dash pattern=on 2.2pt off 1.6pt},
 implies/.style={-{Latex[length=1.45mm,width=1.15mm]},
   draw=codeedge,line width=.54pt,shorten <=.28mm,shorten >=.28mm},
 absent/.style={implies,densely dashed,draw=codeedge!65}]
% Main sequence. The Hermitian class is the last one reached.
\node[abovelevel=codes] (c)  at (0,0)     {$\CC$};
\node[abovelevel=codes] (g)  at (0,-1.15) {$\GG$};
\node[abovelevel=codes] (r)  at (0,-2.30) {$\RR$};
\node[abovelevel=codes] (n)  at (0,-3.45) {$\Nzero$};
\node[abovelevel=codes] (q)  at (0,-4.60) {$\QQ$};
\node[abovelevel=codes] (d)  at (0,-5.75) {$\QD$};
\node[lastlevel=codes]  (h)  at (0,-6.90) {$\HH$};
\node[missed]           (sr) at (0,-8.05) {$\RSym$};
% The terminal class of each side chain and both arms of each diamond.
\node[abovelevel=codee] (er)  at (4.8,-2.30) {$\EE$};
\node[abovelevel=codee] (pt)  at (4.8,-4.60) {$\PP$};
\node[lastlevel=codee]  (pto) at (2.4,-6.90) {$\PTO$};
\node[abovelevel=codej] (j)   at (-1.6,-2.30) {$\JJ$};
\node[abovelevel=codej] (jo)  at (-1.6,-3.45) {$\JO$};
\node[lastlevel=codej]  (js)  at (-1.6,-4.60) {$\JS$};
\node[abovelevel=codeu] (u)   at (2.4,-2.30) {$\UA$};
\node[lastlevel=codeu]  (us)  at (1.6,-4.60) {$\US$};
\node[lastlevel=codeu]  (uo)  at (3.2,-4.60) {$\UO$};
\node[abovelevel=codev] (vt)  at (-4,-2.30) {$\VT$};
\node[lastlevel=codev]  (vs)  at (-3.2,-4.60) {$\VS$};
\node[lastlevel=codev]  (vo)  at (-4.8,-4.60) {$\VO$};
\node[missed]           (sc)  at (-4,-6.90) {$\CSym$};
\foreach \x/\y in {h/d,d/q,q/n,n/r,r/g,g/c,js/jo,jo/j,pt/er}
  \draw[implies] (\x.north)--(\y.south);
\draw[implies] (h.west)--(vs.south east);
\draw[implies] (h.north west)--(js.south);
\draw[implies] (j.north)--(g.south west);
\draw[implies] (u.north west)--(g.south east);
\draw[implies] (er.north west)--(g.east);
\draw[implies] (h.north east)--([xshift=-3.5mm]us.south);
\draw[implies] (uo.north east)--([xshift=-2.7mm]er.south);
\draw[implies] (pto.east)--(pt.south);
\draw[implies] (vs.north)--([xshift=3mm]vt.south);
\draw[implies] (vo.north)--([xshift=-3mm]vt.south);
\draw[implies] (us.north)--([xshift=-3mm]u.south);
\draw[implies] (uo.north)--([xshift=3mm]u.south);
\draw[implies] ([xshift=-3mm]pto.north)--(us.south);
\draw[implies] ([xshift=3mm]pto.north)--(uo.south);
\draw[absent] (sr.north)--(h.south);
\draw[absent] (sr.west)--(sc.south east);
\draw[absent] (sr.east)--(pto.south west);
\draw[absent] ([xshift=3mm]sc.north)--(vs.south);
\draw[absent] ([xshift=-3mm]sc.north)--(vo.south);
% Reorder by coordinate, preserving each branch colour.
\draw[codeedge!35] (5.83,.25)--(5.83,-8.3);
\node[text=codeink] at (7.95,-.47)
  {$A=\begin{pmatrix}1&\mathrm i\\-\mathrm i&2\end{pmatrix}$};
\node[font=\small\sffamily,text=codeink] at (6.75,-1.60) {Slot};
\node[font=\small\sffamily,text=codeink] at (8.72,-1.60) {Last level};
\draw[codeedge!65] (6.13,-1.95)--(9.77,-1.95);
\foreach \slot/\digitcode/\level/\y in
  {s/{\bcode5}/{\HH}/-2.43,e/{\bcode3}/{\PTO}/-3.39,j/{\bcode3}/{\JS}/-4.35,
   u/{\bothdepth}/{\US,\,\UO}/-5.31,v/{\bothdepth}/{\VS,\,\VO}/-6.27}{
  \node[text=code\slot] at (6.75,\y) {$\slot=\digitcode$};
  \node[text=code\slot] at (8.72,\y) {$\level$};}
\draw[codeedge!35] (6.13,-5.79)--(9.77,-5.79);
\draw[codeedge!65] (6.13,-6.75)--(9.77,-6.75);
\node[font=\large,text=codeink] at (7.95,-7.60) {$\wcode{533B|B}$};
\end{tikzpicture}
\caption{Reading an exact code on the hierarchy of \cref{fig:hierarchy}.
Dark boxes mark the deepest memberships in each coordinate. Pale boxes
follow by inclusion. The same $D=\diag(1,-1)$ serves on both arms of
each diamond, giving two double frames. The dashed boxes are precisely
the failed tests, $\CSym$ and $\RSym$, since $A^{\mathsf T}\ne A$.}
\label{fig:code-hierarchy}
\end{figure}

\FloatBarrier

\paragraph{From a matrix to a region.}

Inside $\GG$ the order $(s,e,j,u\mid v)$ stays fixed throughout
this volume. A region can leave several values open, while an individual
matrix in $\GG$ has one exact value in every slot. Write $\mathcal A[\gamma]$ for
the set selected by $\gamma$. For example,
\[
 \cset{3200|.}=\QQ\cap\PP,\qquad
 \cset{3200|3}=\QQ\cap\PP\cap\CSym,\qquad
 \cset{300S|.}=\QQ\cap\US .
\]
Here the square selects the symmetric arm, including its overlap
with the orthogonal arm. Replacing it by a plain two selects
$\QQ\cap(\US\cup\UO)$. The two selections agree through size seven
and differ from size eight, when $\wmat{423O|B}$ lies in the larger
set alone by \cref{thm:gi-ru-full}.

The endpoint of the main sequence illustrates the difference
between a class selector and an exact position. By
\eqref{eq:code21-real-symmetric},
\[
 \cset{6000|.}=\cset{5000|3}=\HH\cap\CSym=\RSym .
\]
Thus the plain $5$ together with $v=3$ selects precisely depth $6$.
For instance, setting the off-diagonal entries of $A$ in
\cref{fig:code-hierarchy} to zero gives $\diag(1,2)$. This restores
transpose symmetry while preserving Hermiticity. Both dashed classes
are gained, so the first and last slots change together,
\[
 \wcode{533B|B}\quad\longmapsto\quad\wcode{633B|3}.
\]

\paragraph{Selecting several exact values.}
Within an underlined code, brackets list the allowed values of
one coordinate. A dot leaves a coordinate unspecified. In the last
slot $\overline{\mathtt3}$ means $v\ne3$ and allows $\varnothing$.
For instance,
\begin{equation}
 \selectcode{[34]}{2}{[23]}{[1O]}{N}
 \quad\Longleftrightarrow\quad
 \begin{gathered}
 s\in\{3,4\},\quad e=2,\quad j\in\{2,3\},\\
 u\in\{1,\cirdepth\},\qquad v\ne3 .
 \end{gathered}
 \label{eq:code21-selection}
\end{equation}
This selects the non-Hermitian part of $\QQ$ with strictly oblique
PT symmetry, an orthogonal adjoint witness and an antiunitary
symmetry but no involutory antiunitary symmetry. It excludes complex
symmetry. The brackets describe a union of exact positions.
Exactly sixteen positions satisfy this selection. Its minimum
size is eight, witnessed by $\wcode{323O|B}$. The position
$\wcode{323O|O}$ first occurs at ten
(\cref{sec:general-signed-ledger}).

\paragraph{Individual witnesses.}
For $A_t=\left(\begin{smallmatrix}\mathrm i&t\\-1/t&-\mathrm i\end{smallmatrix}\right)$,
$t>0$, consider the selection that fixes $(s,e,j)=(0,1,3)$ and
requires a symmetric unitary witness on each diamond, with $v\ne3$.
By \cref{ex:fullcode-At},
\begin{equation}
 \begin{aligned}
 A_1&\ \longmapsto\ \wcode{013B|B},\\
 A_2&\ \longmapsto\ \wcode{013S|S}.
 \end{aligned}
 \qquad\text{Both satisfy }\selectcode{0}{1}{3}{[SB]}{[SB]} .
 \label{eq:At-selection}
\end{equation}
The two exact codes distinguish the real orthogonal witnesses.
$A_1$ admits one on each diamond, whereas $A_2$ admits neither.
The common selection leaves precisely those two tests open.

A witness $W$ carries its exact five-digit position as a subscript.
For example, $\wmat{010O|-}$ in \eqref{eq:general-K6} lies in
$\EE\setminus\PP$ and $\UO\setminus\US$, outside $\RR$,
$\mathcal J$ and $\VT$. An index such as the $2$ in
$\wmat[2]{003S|S}$ distinguishes representatives. The index
$\mathrm c$ marks the representative selected in a witness table.
Parameter-dependent families keep their own names. The reverse
index in \cref{sec:witness-reverse-index} relates them to the codes.

\paragraph{Euler diagrams and counts.}
A bracketed number after an exact code, when shown, gives the
size of that witness. A stand-alone number inside a region gives
its minimum size. Disjoint real scalar padding is understood at
larger sizes. Each minimum refers to the conditions specified in
the corresponding theorem or caption. In the planar view of
\cref{fig:Euler-junction-union} a plain one requires membership
and an underlined zero excludes membership. Thus $\pcode{1100|.}$
selects $(\RR\cap\EE)\setminus(\mathcal J\cup\UA)$ at any
transpose depth. The tetrahedral view shows only projected spheres.

To find the first size of a region, retain the exact codes that meet
its conditions and take the least of their minimum sizes. An empty
list excludes the region in every size. The selection in
\eqref{eq:At-selection} first occurs at size two. The exhibited
matrices attain it, and every scalar in $\GG$ has $s=6$.
\Cref{sec:refined-full-count} determines the minimum sizes needed to
apply this rule to any combination of membership conditions.

\section{Examples in the five coordinates}
\label{sec:first-examples}

For the family $A_\gamma$ in \eqref{eq:gamma-model}, only the spectral
coordinate changes as $|\gamma|$ increases. \Cref{sec:complex-symmetric}
explains how complex symmetry relates the parity to an adjoint witness.

\begin{center}\small
\begin{tabularx}{\linewidth}{@{}lcX@{}}\toprule
Parameter & Full code & Classification\\\midrule
$\gamma=0$ & $\wcode{633B|3}$ & Real symmetric and Hermitian.\\[4pt]
$0<|\gamma|<1$ & $\fullpos{333}{\bothdepth}{\bcode3}$ & Simple real spectrum and quasi-Hermiticity.\\[4pt]
$|\gamma|=1$ & $\fullpos{233}{\bothdepth}{\bcode3}$ & A single Jordan block of length two at zero.\\[4pt]
$|\gamma|>1$ & $\fullpos{033}{\bothdepth}{\bcode3}$ & A nonreal conjugate pair.\\
\bottomrule
\end{tabularx}\end{center}
For every $\gamma$ the exchange matrix $\mathcal P$ above is a real
orthogonal parity. Since $A_\gamma$ is complex symmetric,
$A_\gamma^\dagger=A_\gamma^*$, and $M=\mathcal P$ is also a symmetric
unitary adjoint witness. Hence $e=j=3$, $u=\bothdepth$ and
$v=3$ throughout. At $\gamma=0$ the matrix is also Hermitian,
giving $s=6$ by \eqref{eq:code21-real-symmetric}.
The nonreal diagonal rules out $\QD$ for
$\gamma\ne0$ by \cref{thm:QD-cycles}. At $|\gamma|=1$ the matrix
is nonzero and squares to zero, giving $s=2$ by
\cref{prop:Nzero-jordan}. Thus only the main-sequence
coordinate changes at the collision and on either side of it.

For the amplifier \eqref{eq:amplifier} at $\gamma\ne0$ the two
off-diagonal entries have ratio $-1$, excluding $\QD$ by the same
cycle test. Its transformed witnesses give the same first four
coordinates as for $A_\gamma$. Only $v$ changes,
from $3$ to $\bothdepth$, since $B_\gamma$ is nonsymmetric and
$Z$ is both symmetric unitary and real orthogonal. At $\gamma=0$
both matrices are real symmetric.

The spectral coordinate also records the choice of energy origin.
At $|\gamma|=1$, restoring a nonzero common real shift $\beta I$
in the optical generator multiplies the solution by a phase
$\mathrm{e}^{-\mathrm i\beta\tau}$. The intensities are unchanged, but
$J_2(0)$ becomes $J_2(\beta)$, so $s$ drops from $2$ to $1$
by \cref{prop:Nzero-jordan}.

The next examples compare the full code with seven individual
membership tests. The first five tests follow the main sequence
upward. A dash marks a failed test. The code also distinguishes
$\Nzero$ from $\RR$ and $\QD$ from $\QQ$.
Here $N_2=E_{12}\in M_2(\C)$ and $J_2(1)=I_2+N_2$.
\begin{center}\small
\setlength{\tabcolsep}{3.6pt}\renewcommand{\arraystretch}{1.32}
\begin{tabularx}{\linewidth}{@{}Xcccccccc@{}}
\toprule
Example & Full code & $\HH$ & $\QQ$ & $\RR$ & $\GG$ & $\CC$ & $\PP$ & $\CSym$\\\midrule
$\diag(1,2)$ & $\wcode{633B|3}$ & yes&yes&yes&yes&yes&yes&yes\\
$\begin{psmallmatrix}1&1\\0&2\end{psmallmatrix}$ & $\wcode{333B|B}$ &--&yes&yes&yes&yes&yes&--\\
$J_2(1)$ & $\wcode{133B|B}$ &--&--&yes&yes&yes&yes&--\\
$\begin{psmallmatrix}0&1\\-1&0\end{psmallmatrix}$ & $\wcode{033B|B}$ &--&--&--&yes&yes&yes&--\\
$\mathrm i I_n$ & $\underline{(M_n(\C)\setminus\CC\mid\bcode3)}$ &--&--&--&--&--&--&yes\\
$A_{\gamma=1}$ in \eqref{eq:gamma-model} & $\wcode{233B|3}$ &--&--&yes&yes&yes&yes&yes\\
Hermitian triangle, \cref{ex:hermitian-triangle} & $\wcode{503S|S}$ &yes&yes&yes&yes&yes&--&--\\
$(1+\mathrm i)N_2$ & $\wcode{201S|B}$ &--&--&yes&yes&yes&--&--\\
$C$ in \cref{ex:negative-square} & $\wcode{013B|B}$ &--&--&--&yes&yes&--&--\\
Mismatched blocks, \cref{ex:mismatch} & $\underline{(\CC\setminus\GG\mid\bothdepth)}$ &--&--&--&--&yes&--&--\\
\bottomrule
\end{tabularx}
\end{center}
For the real matrices take $\mathcal P=I$. For the three nonsymmetric
real rows, symmetric orthogonal witnesses for both adjoint and
transpose are, in order,
\[
 \frac1{\sqrt2}\begin{pmatrix}-1&1\\1&1\end{pmatrix},\qquad
 \begin{pmatrix}0&1\\1&0\end{pmatrix},\qquad \diag(1,-1).
\]
Both $J_2(1)$ and $(1+\mathrm i)N_2$ have defective real spectrum.
The first has its defect at one, the second at zero. Their codes
also show that only the first admits a real parity.

In the optical dimer the code changes at the eigenvalue collision,
although the same parity works throughout. Can a bulk gap close
and reopen while the code at every momentum stays the same?

\section[Pointwise symmetry and band topology in a Chern insulator]%
{Pointwise symmetry and band topology\\in a Chern insulator}
\label{sec:chern-insulator}
The two insulating phases below agree on all twenty-one tests at
every crystal momentum. Only one admits a continuous periodic
commuting antilinear symmetry. The other has an edge state that
crosses zero energy.

\paragraph{The bulk Hamiltonian.}
Consider the two-band Qi--Wu--Zhang model \cite{QiWuZhang} in the
convention of \cite[Eq.~(6.1)]{AsbothQWZ}. Fix the orbital basis and
set the lattice spacing and hopping energy scale to one. For
$k=(k_x,k_y)$ on the torus $\mathbb T^2=(\R/2\pi\mathbb Z)^2$, put
\begin{equation}
 \begin{aligned}
 H_m(k)&=\bm d\cdot\bm\sigma
       =\begin{pmatrix}z&x-\mathrm i y\\x+\mathrm i y&-z\end{pmatrix},\\
 \bm d&=(x,y,z)=(\sin k_x,\sin k_y,m+\cos k_x+\cos k_y).
 \end{aligned}
 \label{eq:qwz}
\end{equation}
Here $\bm\sigma=(\sigma_x,\sigma_y,\sigma_z)$ are the Pauli matrices
with $\sigma_z=\diag(1,-1)$. Since $H_m^2=|\bm d|^2I$ and
$\tr H_m=0$, the energies are $\pm|\bm d|$. At half filling the lower
band is occupied. A gap closing requires $x=y=z=0$. At the four points
$(0,0),(\pi,0),(0,\pi),(\pi,\pi)$ where $x=y=0$, the respective values
of $z$ are $m+2,m,m,m-2$. On passing from $m=1$ to $m=3$ the gap
therefore closes only at $m=2$ and $k=(\pi,\pi)$.

\paragraph{The same code throughout the transition.}
Write $H=H_m(k)$ and $R=x\sigma_x+z\sigma_z$. Then $R$ is real
symmetric, $R^2=(x^2+z^2)I$ and $R\sigma_y=-\sigma_y R$. Hence
\[
 \mathcal P(k)=
 \begin{cases}
 R/\sqrt{x^2+z^2},&x^2+z^2>0,\\
 \sigma_x,&x=z=0
 \end{cases}
 \quad\Longrightarrow\quad
 H\mathcal P=\mathcal P H^*=\mathcal P H^{\mathsf T}.
\]
Indeed $H^*=R-y\sigma_y$, and $\sigma_x$ also anticommutes with
$\sigma_y$. In both cases $\mathcal P$ is a real symmetric orthogonal
involution. It gives $e=3$ and both arms of each diamond. Hermiticity
gives the adjoint witness $I$, so $j=3$. Finally,
$H-H^{\mathsf T}=2y\sigma_y$, and $H$ is real symmetric precisely
when $y=0$. The exact code in the fixed basis is thus
\begin{equation}
 \operatorname{code}(H_m(k))=
 \begin{cases}
   \wcode{633B|3},& k_y\equiv 0\text{ or }\pi\pmod{2\pi},\\
   \wcode{533B|B},& \text{otherwise}.
 \end{cases}
 \label{eq:qwz-code}
\end{equation}
The right side is independent of $m$. Even at the gap closing,
$H_m(\pi,\pi)=(m-2)\sigma_z$ retains the first code.

\paragraph{The occupied band.}
For a gapped system let $\bm n=\bm d/|\bm d|$ and let
$\Pi=(I-\bm n\cdot\bm\sigma)/2$ project onto the lower band.
Write $\partial_j=\partial/\partial k_j$ and orient the torus by
$\mathrm d k_x\wedge\mathrm d k_y$. With the sign convention of
\cite[Eq.~(3)]{SticletChern}, its first Chern number is
\begin{equation}
 \begin{aligned}
 C_m&=\frac{\mathrm i}{2\pi}\int_{\mathbb T^2}
       \tr\!\left(\Pi[\partial_x\Pi,\partial_y\Pi]\right)
           \,\mathrm d k_x\,\mathrm d k_y\\
    &=\frac{1}{4\pi}\int_{\mathbb T^2}
       \bm n\cdot(\partial_x\bm n\times\partial_y\bm n)
           \,\mathrm d k_x\,\mathrm d k_y .
 \end{aligned}
 \label{eq:qwz-degree}
\end{equation}
Indeed the Pauli commutator is
$[\bm a\cdot\bm\sigma,\bm b\cdot\bm\sigma]
 =2\mathrm i(\bm a\times\bm b)\cdot\bm\sigma$ and
$\tr(\Pi\sigma_j)=-n_j$. The last expression is the signed area
swept out on the unit sphere divided by $4\pi$, hence the degree of
$\bm n$. Reversing the orientation reverses the sign of $C_m$.

Count the preimages of the north pole. They are the points listed
above with $z>0$. At each,
$\det\bigl(\partial(n_x,n_y)/\partial(k_x,k_y)\bigr)
 =\cos k_x\cos k_y/z^2$, so the four possible signs in order are
$+,-,-,+$. Thus
\[
 C_1=1-1-1=-1,\qquad C_3=1-1-1+1=0 .
\]
The sign for $m=1$ is opposite to the convention for $Q$ in
\cite[Eq.~(6.5), preprint]{AsbothQWZ}. At $m=2$ the lower band
is no longer isolated and this invariant is undefined. The gap closing
changes the topology without changing \eqref{eq:qwz-code}.

\paragraph{Can a commuting antilinear symmetry be chosen continuously?}
We ask for $S(k)K$ at the \emph{same} momentum, as in
\cref{sec:fixed-structures}. Physical time reversal generally relates
$k$ to $-k$. The adjoint equation is a separate test and has the
fixed witness $I$ in both Hermitian phases.

\begin{proposition}[Three levels of antilinear symmetry]
\label{prop:family-witnesses}
For continuous families of $2\times2$ matrices on $\mathbb T^2$,
both implications in \cref{sec:fixed-structures} are strict.
The table gives the existence of each type of witness in
$\GL(2,\C)$. The answers remain valid if the witnesses must
be real orthogonal involutions.
\begin{center}
\normalfont\small
\begin{tabular}{@{}lccc@{}}
\toprule
Family & Fixed & Continuous and periodic & Pointwise\\
\midrule
Optical dimer $A_{2\sin k_x}$ & Yes & Yes & Yes\\
Trivial insulator $H_3(k)$ & No & Yes & Yes\\
Chern insulator $H_1(k)$ & No & No & Yes\\
\bottomrule
\end{tabular}
\end{center}
\end{proposition}
\begin{proof}
\emph{One witness for the dimer.}
In \eqref{eq:gamma-model}, $A_\gamma=\sigma_x+\mathrm i\gamma\sigma_z$.
Since $\sigma_z\sigma_x=-\sigma_x\sigma_z$,
$A_\gamma\sigma_x=\sigma_x A_\gamma^*$ for every real $\gamma$.
Taking $\gamma=2\sin k_x$ puts the dimer on the same
parameter torus as the two insulators. The real orthogonal
involution $\sigma_x$ still works at both exceptional values $\gamma=\pm1$.

\emph{No fixed witness for either insulator.}
Let $m=1$ or $3$ and suppose $H_m(k)S_0=S_0H_m(k)^*$ for
all $k$. It suffices to test this equation at three momenta, where
\[
 \begin{aligned}
 H_m(0,0)&=(m+2)\sigma_z,\\
 H_m(\pi/2,0)&=\sigma_x+(m+1)\sigma_z,\\
 H_m(0,\pi/2)&=\sigma_y+(m+1)\sigma_z .
 \end{aligned}
\]
The first matrix is real with distinct diagonal entries, so $S_0$
is diagonal. The second is real as well and forces $S_0$ to commute
with $\sigma_x$, so its two diagonal entries agree. Substituting
$S_0=cI$ in the third equation gives $2c\sigma_y=0$, since
$\sigma_y^*=-\sigma_y$. Thus $S_0=0$, which is inadmissible.
The successive solution spaces have complex dimensions $2,1,0$,
so the accumulated equations have ranks $2,3,4$.

\emph{A continuous choice for $m=3$.}
The parity giving \eqref{eq:qwz-code} works pointwise for both
masses. For $m=3$, $z=3+\cos k_x+\cos k_y\geq1$. The denominator
$\sqrt{x^2+z^2}$ never vanishes, so this parity is smooth and
periodic on the entire torus. This shows that a family with a continuous
witness need not have a fixed one.

\emph{The obstruction for $m=1$.}
At $k=(\pi,\pi/2)$ the denominator vanishes even though the
bands are separated. To exclude \emph{every} continuous choice
we use the occupied band. Suppose a continuous periodic
$S(k)\in\GL(2,\C)$ satisfies the intertwining equation.
The lower eigenspaces of $H_1$ form a complex line bundle $L$.
If $H_1v=-|\bm d|v$, then
\[
 H_1 S v^*=S H_1^*v^*=-|\bm d|S v^* .
\]
Thus $S$ maps the conjugate line $\overline L_k$ isomorphically
onto $L_k$ at every $k$. Continuity and periodicity give a bundle
isomorphism $\overline L\simeq L$ over the torus.

To see the consequence for the Chern number, choose local normalized
lower-band eigenvectors $v_i$. On overlaps $v_j=g_{ij}v_i$ with
$|g_{ij}|=1$. The conjugate frames obey
$v_j^*=g_{ij}^{-1}v_i^*$, so their transition phases have opposite
winding numbers. Hence $\overline L$ has Chern number $-C_1$.
Isomorphic line bundles have equal Chern numbers, which would give
$C_1=-C_1$, contradicting $C_1=-1$. This proves that pointwise
existence need not give a continuous choice.

Every affirmative entry uses a real orthogonal involution, and
every exclusion holds even in $\GL(2,\C)$. This proves both
versions of the assertion.
\end{proof}

\paragraph{A mode at an open edge.}
To see a physical consequence, keep $q=k_y$ and open the lattice
in the $x$ direction \cite{AsbothQWZ,MongShivamoggi}. Set
\[
 B_m(q)=\sin q\,\sigma_y+(m+\cos q)\sigma_z,\qquad
 T=(\sigma_z-\mathrm i\sigma_x)/2 .
\]
The bulk Hamiltonian is
$B_m(q)+\mathrm e^{\mathrm i k_x}T+\mathrm e^{-\mathrm i k_x}T^\dagger$.
For this boundary calculation only, take the half-line $r=1,2,\ldots$
with $\psi_0=0$. The eigenvalue equation is
\begin{equation}
 T^\dagger\psi_{r-1}+B_m(q)\psi_r+T\psi_{r+1}=E\psi_r .
 \label{eq:qwz-edge}
\end{equation}
For $u=(1,\mathrm i)^{\mathsf T}/\sqrt2$ one has
$\sigma_yu=u$, $T^\dagger u=0$ and $Tu=\sigma_z u$.
Substitution of $\psi_1=u$, $\psi_{r+1}=\lambda\psi_r$ gives
\[
 (\sin q-E)u+(m+\cos q+\lambda)\sigma_z u=0 .
\]
The two spinors are orthogonal, so
$E=\sin q$ and $\lambda=-(m+\cos q)$. The squared norm is
$\sum_{r\geq1}|\lambda|^{2(r-1)}$, finite precisely for
$|m+\cos q|<1$. At $m=1$ this branch crosses zero at $q=\pi$
with slope $-1$. There $\lambda=0$ and the state occupies only
the first layer.

For $m=3$ we can rule out \emph{every} zero mode. The on-site
term differs from $3\sigma_z$ by a matrix of norm one. The hopping
term also has norm at most one, since it is the compression of the
full-line operator with Fourier symbol
$\sin k_x\,\sigma_x+\cos k_x\,\sigma_z$, whose square is $I$.
The reverse triangle inequality therefore gives
$\|H_{\mathrm{edge}}\psi\|\geq(3-1-1)\|\psi\|$ for the operator in
\eqref{eq:qwz-edge}. The gap about zero persists at the boundary.

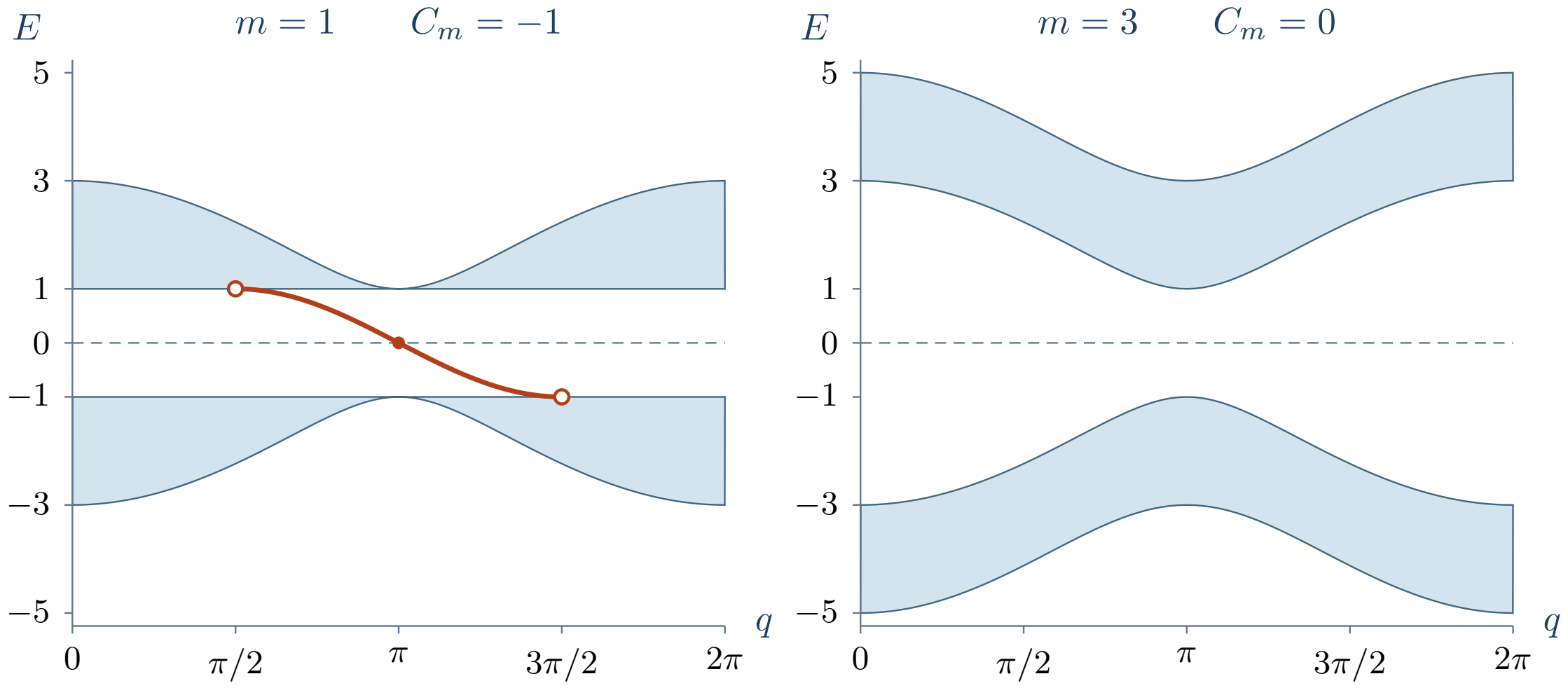
\begin{figure}[!htbp]
\centering
\definecolor{qwzband}{HTML}{D4E4EE}
\definecolor{qwzoutline}{HTML}{426783}
\definecolor{qwzedge}{HTML}{B2401B}
\begin{tikzpicture}[font=\small, x=3.08cm,y=.51cm,
    band/.style={fill=qwzband,draw=qwzoutline,line width=.45pt},
    axis/.style={draw=inkblue!70,line width=.45pt}]
 \foreach \mass/\shiftx/\chval in {1/0/-1,3/7.44/0}{
  \begin{scope}[xshift=\shiftx cm]
   \node[text=inkblue] at (1,5.91) {$m=\mass\qquad C_m=\chval$};
   \foreach \sgn in {1,-1}{
     \path[band]
       plot[domain=0:2,samples=81,variable=\t]
         (\t,{\sgn*sqrt(1+(\mass+1)^2+2*(\mass+1)*cos(180*\t))})
       -- plot[domain=2:0,samples=81,variable=\t]
         (\t,{\sgn*sqrt(1+(\mass-1)^2+2*(\mass-1)*cos(180*\t))})
       -- cycle;
   }
   \draw[axis,densely dashed] (0,0)--(2,0);
   \draw[axis] (0,5.24)--(0,-5.24)--(2,-5.24);
   \foreach \en in {-5,-3,-1,0,1,3,5}
     \draw[axis] (0,\en)--(-.024,\en) node[left,black,font=\footnotesize] {$\en$};
   \foreach \p/\lab in {0/0,.5/{\pi/2},1/\pi,1.5/{3\pi/2},2/{2\pi}}
     \draw[axis] (\p,-5.24)--(\p,-5.38) node[below,black,font=\footnotesize] {$\lab$};
   \node[inkblue] at (-.14,5.85) {$E$};
   \node[inkblue] at (2.12,-5.24) {$q$};
   \ifnum\mass=1
     \draw[draw=qwzedge,line width=1.3pt]
        plot[domain=.5:1.5,samples=61,variable=\t] (\t,{sin(180*\t)});
     \foreach \p/\en in {.5/1,1.5/-1}
       \draw[draw=qwzedge,fill=white,line width=.85pt] (\p,\en) circle[radius=1.9pt];
     \fill[qwzedge] (1,0) circle[radius=1.7pt];
   \fi
  \end{scope}
 }
\end{tikzpicture}
\caption{Two phases with identical pointwise codes. Blue shading shows
the bulk energies as $k_x$ varies at fixed $q=k_y$. The orange curve
is the left-edge mode at $m=1$. Its filled point marks the zero-energy
crossing and the open ends mark loss of localization. At $m=3$ the
open system has no spectrum in $(-1,1)$.}
\label{fig:qwz-edge}
\end{figure}

For the comparison in \cref{fig:qwz-edge}, put $a=m+\cos q$.
At fixed $q$ the squared bulk energy is
$\sin^2q+1+a^2+2a\cos k_x$. Its extreme values are
$\sin^2q+(|a|\pm1)^2$. At $m=1$ the edge branch joins the bulk
at $q=\pi/2,3\pi/2$, where $|\lambda|=1$ and the solution ceases
to be square summable.

\FloatBarrier

Returning to \cref{sec:fixed-structures}, both phases admit a parity at each
momentum. Only $H_3$ admits a continuous periodic choice, and neither
phase admits a fixed one. The difference between their edge spectra
reflects how the occupied eigenspaces fit together over the torus.
The hierarchy and the catalogue below concern individual matrices.

\section{Proofs, examples and computational data}
\label{sec:roadmap}
\paragraph{Classification and hierarchy.}
\Cref{chap:classification} develops the main sequence and the
four branches in turn. To test a given matrix, start with
\cref{fig:membership-workflow} and the detailed procedure in
\cref{sec:complete-decision-workflow}. In particular,
\cref{thm:matched-polar,prop:matched-ascent} reduce several
unitary and orthogonal tests to rank questions. The test for
a real parity reduces to polynomial feasibility. \Cref{tab:all-class-dimensions}
gives the maximal real dimensions of all twenty-one classes and
\cref{thm:closure-list} gives their Euclidean closures.
For a direct proof of \cref{main:order}, read
\crefrange{sec:characteristic-pseudo}{sec:complex-symmetric}
and then \cref{sec:hierarchy-completeness}, where sixteen base
matrices certify all failed inclusions across dimensions.
\Cref{sec:optimal-separation} proves the lower bounds and
the uniqueness of the minimum sublists within this construction.

\paragraph{Intersections and patterns.}
\Cref{chap:intersections} resolves the two diamonds and the eleven
junction questions, then compares each of the ten pairs of
coordinates. The \hyperref[sec:auxiliary-examples]{six additional
witnesses} distinguish finer intersections. The restrictions on
the coordinates lead to the dimension-by-dimension
proof of \cref{main:patterns}. \Cref{prop:J-separation-choices}
compares three ways to choose witnesses for $\mathcal J$. At
$n\geq4$ the minimum falls from four to three to one as the
choice widens. \Cref{cor:single-separator,cor:PT-separation-cost}
give the unrestricted minimum for each class and the cost of
including a single $\PP$ separator in a shared family. The closing
example shows why a code alone need not determine whether a given
matrix belongs to the closure of another region.

\paragraph{Related results.}
\Cref{chap:literature} places these results in the context of earlier
matrix classifications. \Cref{chap:trace-lengths} develops the
sharp odd-word test, trace detection for Hermitian families and
the results on Specht's criterion. The unrestricted conjecture
there is independent of both main theorems.
\Cref{chap:technical-support} gives supplementary arguments
used in the comparisons.

\paragraph{Reproducibility.}
The source distribution includes the programs and data in
\texttt{anc/}. The program \texttt{hierarchy\_checks.py} checks
the separating matrices and optimal sublists against
\cref{main:order} without reading the catalogue. It also verifies
the worked example and the separation thresholds in
\cref{fig:code-hierarchy,fig:separation-map}. The command
\texttt{python anc/lookup.py -{}-check} compares the separation
tables in \cref{sec:shortest-separators} directly with the catalogue.
The script \texttt{anc/physics\_checks.py} checks the matrix identities
in the six physical examples. For \cref{sec:chern-insulator} it checks
the successive ranks in \cref{prop:family-witnesses},
the signed counts for \eqref{eq:qwz-degree} and the boundary recurrence
in \eqref{eq:qwz-edge}. The continuity obstruction is proved in the text.
Other programs verify witnesses and catalogue counts,
sample the Euler diagrams and reproduce the trace enumeration in
\cref{sec:odd-wg}. The proofs supply the dimension bounds and
universal implications used in these checks.
The file \texttt{anc/README.md} lists the commands, dependencies,
data conventions and scope of each check.

\chapter{Classification and proof of the hierarchy}\label{chap:classification}
This chapter proves \cref{main:order}. We first establish the
implications in \cref{thm:hierarchy} by comparing spectral data
and the admissible witnesses. To prove completeness we must
also separate the classes in every direction left open by the arrows.

\Cref{sec:characteristic-pseudo,sec:real-positive-hierarchy}
develop the main sequence. The real conjugation, adjoint and
antiunitary branches follow in
\cref{sec:real-parity,sec:orthogonal-adjoint-branch,sec:antiunitary-branch}.
\Cref{sec:complex-symmetric} develops the transpose branch, compares
the three types of unitary witness and places eight related families
outside the diagram. From there one can go directly to
\cref{sec:hierarchy-completeness} for the converse. The proof
uses sixteen explicit matrices and their size-dependent sublists
to certify the whole order. \Cref{sec:optimal-separation} proves
that both the collection and these sublists are as small as possible.
It also shows that every separating sublist of this collection
contains the displayed one in the given size.

For the individual classes,
\cref{sec:parameters,sec:membership-algorithms,sec:class-closures}
give maximal real dimensions, membership tests and Euclidean
closures. After proving completeness we count the codes allowed
by nesting. \Cref{chap:intersections} determines which codes
occur and gives a witness at the first possible size of each.

\section{Real characteristic polynomials and pseudo-Hermiticity}
\label{sec:characteristic-pseudo}
\label{sec:traces-schur}
The first node of the hierarchy, $\CC$, is determined by ordinary
power traces. This imposes conjugate pairing of roots, but does not
yet give the matching Jordan structure of $\GG$ or the all-real
spectrum of $\RR$. We first pass from coefficient reality to the
matching-Jordan, real-form, and metric descriptions of $\GG$;
spectral reality is treated in \cref{sec:real-positive-hierarchy}.
\subsection{Newton identities give the conjugate-pairing criterion}
Put $s_k=\tr(A^k)$, including $s_0=n$, and write
\begin{equation}
 \chi_A(t)=t^n+c_1t^{n-1}+\cdots+c_n,\qquad c_0=1.
\end{equation}
Newton identities read
\begin{equation}
 c_k=-\frac1k\sum_{j=1}^k c_{k-j}s_j,\qquad 1\leq k\leq n.
 \label{eq:newton}
\end{equation}
For $k>n$, Cayley--Hamilton yields
\begin{equation}
 s_k+c_1s_{k-1}+\cdots+c_ns_{k-n}=0.\label{eq:trace-recursion}
\end{equation}
Thus traces of higher powers introduce no new independent spectral invariants.

\begin{theorem}[Real characteristic polynomial]\label{thm:real-char}
For an arbitrary complex matrix, the following are equivalent:
\begin{enumerate}[label=(\roman*)]
\item $\chi_A\in\R[t]$;
\item $s_1,\ldots,s_n$ are real;
\item every nonreal eigenvalue occurs with its conjugate, with equal
algebraic multiplicity.
\end{enumerate}
No assumption about diagonalizability is needed.
\end{theorem}
\begin{proof}
Equation \eqref{eq:newton} recursively proves (ii)$\Rightarrow$(i).
A real polynomial has conjugate roots with equal multiplicities, proving
(i)$\Rightarrow$(iii). Finally $\tr(A^k)=\sum_j\lambda_j^k$ even for
Jordan blocks. A conjugate pair contributes
$\lambda^k+\left(\lambda^{*}\right)^{\,k}=2\operatorname{Re}(\lambda^k)$, so
(iii)$\Rightarrow$(ii).
\end{proof}
For example,
\begin{align}
 c_1&=-s_1,&c_2&=\frac{s_1^2-s_2}{2},\\
 c_3&=-\frac{s_1^3-3s_1s_2+2s_3}{6},&
 c_4&=\frac{s_1^4-6s_1^2s_2+3s_2^2+8s_1s_3-6s_4}{24}.
\end{align}
Real coefficients constrain the spectrum to the real axis and conjugate
pairs, but do not force the spectrum to lie entirely on the real axis.

\subsection{Trace reality in entrywise and Hermitian coordinates}
For either decomposition $A=X+\mathrm{i}Y$ with $X,Y$ real, or $A=H+\mathrm{i}G$ with $H,G$
Hermitian, cyclicity of trace gives the first four reality conditions.
In the real decomposition they are
\begin{align}
 \tr Y&=0,\label{eq:odd1}\\
 \tr(XY)&=0,\\
 3\tr(X^2Y)-\tr(Y^3)&=0,\\
 \tr(X^3Y)-\tr(XY^3)&=0.\label{eq:odd4}
\end{align}
For instance the three terms with one $Y$ in $\tr(X+\mathrm{i}Y)^3$ have the same
trace, giving $3\mathrm{i}\tr(X^2Y)$; the term with three $Y$ is $-\mathrm{i}\tr Y^3$.
The fourth-order equation follows by grouping the four one-$Y$ terms and
the four three-$Y$ terms cyclically. For $n<4$, only the equations
through order $n$ are needed. For $n>4$, also impose
$\operatorname{Im}\tr(A^k)=0$ for $5\leq k\leq n$; the four displayed equations
alone do not suffice. Once the first $n$ traces are real, every
higher trace is real by \eqref{eq:trace-recursion}. The same formulas with $X,Y$ replaced by $H,G$
hold because the traces appearing there are real.

\subsection{Pseudo-Hermiticity and antilinear real forms}
\label{sec:general-symmetry}
Within $\CC$, membership in $\GG$ requires conjugate Jordan partitions
to match, not merely conjugate roots with equal algebraic multiplicities.
This section proves the equivalent real-form, antilinear and indefinite-metric
descriptions, then gives exact input tests.
\subsubsection{Equivalent symmetry, real-form, and metric descriptions}
The following equivalences combine the real-form and Jordan criteria
\cite[Theorem~2]{Carlson}, the Hermitian-intertwiner criterion
\cite[Theorem~1]{RadjaviWilliams} and the symmetry description
\cite{MostafJordan,Scolarici}. The proof constructs both the antilinear
involution and a Jordan metric.
\begin{theorem}[Pseudo-Hermiticity, real forms, and antilinear symmetry]
\label{thm:antilinear}\label{thm:pseudo}
For any $A\in M_n(\C)$, the following are equivalent:
\begin{enumerate}[label=(\roman*)]
\item $A$ has an invertible commuting antilinear symmetry;
\item $A\sim A^{*}$;
\item at every nonreal pair $\lambda,\lambda^{*}$, the multisets of
Jordan-block sizes are identical;
\item $A$ is similar to a real matrix;
\item $A$ has a commuting antilinear involution;
\item $A\sim A^\dagger$;
\item $A$ is pseudo-Hermitian: $A^\dagger\eta=\eta A$ for some
invertible Hermitian $\eta$.
\end{enumerate}
These conditions characterize $\GG$. No diagonalizability,
positivity of $\eta$, or condition $\eta^2=I$ is assumed.
\end{theorem}
\begin{proof}
Writing $\Theta=SK$, equation \eqref{eq:intertwine} proves
(i)$\Rightarrow$(ii). Similarity is equivalent to equality of Jordan forms;
conjugation replaces each $J_m(\lambda)$ by $J_m(\lambda^{*})$,
proving (ii)$\Leftrightarrow$(iii).

Real-eigenvalue Jordan blocks already have real entries. A matching pair of
nonreal blocks, with $\lambda=a+\mathrm{i}b$, is similar to the real block
\begin{equation}
 \begin{pmatrix}J_m(a)&-bI_m\\ bI_m&J_m(a)\end{pmatrix}.
\end{equation}
One sees this by changing from the two conjugate coordinates $z,w$ to
$u=(z+w)/2$, $v=(z-w)/(2\mathrm{i})$. Thus (iii)$\Rightarrow$(iv).
If $A=RBR^{-1}$ with $B$ real, then
\begin{equation}
 \Theta_0=RKR^{-1}=\bigl(R\left(R^{*}\right)^{-1}\bigr)K
 \label{eq:involution-real-form}
\end{equation}
commutes with $A$ and squares to $I$. Finally (v)$\Rightarrow$(i) is immediate.

For (vii)$\Rightarrow$(vi), the metric equation gives $A\sim A^\dagger$.
For (vi)$\Rightarrow$(ii),
every matrix is similar to its transpose: each Jordan block is carried to
its transpose by reversal of its basis order. Applying this to $A^{*}$
shows $A^\dagger\sim A^{*}$, and hence $A\sim A^{*}$.

For (iii)$\Rightarrow$(vii), use the matching Jordan blocks.
Let $F_m$ denote the reversal matrix, with ones on
the anti-diagonal and zeros elsewhere. It is real symmetric, $F_m^2=I$, and
$N_m^{\mathsf{T}}F_m=F_mN_m$ for the nilpotent Jordan block $N_m$. On a real block
$J_m(a)$ choose $\eta_J=F_m$. On a conjugate pair choose
\begin{equation}
 J=\diag(J_m(\lambda),J_m(\lambda^{*})),\qquad
 \eta_J=\begin{pmatrix}0&F_m\\F_m&0\end{pmatrix}.
\end{equation}
Direct multiplication gives $J^\dagger\eta_J=\eta_JJ$ in both cases.
Their direct sum is Hermitian and invertible. If $A=RJR^{-1}$, then
\begin{equation}
 \eta=(R^{-1})^\dagger\eta_JR^{-1}
\end{equation}
is an invertible Hermitian metric for $A$.
\end{proof}
The metric is generally indefinite.\footnote{The characterization by a positive semidefinite inner
product in \cite[Theorem~2]{MostafJordan} was withdrawn in
\cite{MostafJordanErratum}. A basis of vectors of nonnegative
square does not imply that the form is positive semidefinite.}
Congruence by $R^{-1}$ preserves its
inertia, but does not preserve the condition $\eta_J^2=I$. This is why a
Jordan metric that is involutory in canonical coordinates does not prove
membership in the restricted class $\mathcal J$ in the original basis.

This finite-dimensional real-form formulation is classical; its connections
with pseudo-Hermiticity are discussed in
\cite{MostafIII,MostafJordan,Scolarici,Zhang,Ince}.
Existence of a definite metric and definiteness of a prescribed one
are different properties \cite{Scolarici}. For the construction of
a fixed basis from an antiunitary involution see
\cite{BenderBerry,FernandezReal}. When taking fixed parts, one
retains a linearly independent family of nonzero vectors.

\begin{caution}[Replacing an antilinear symmetry]
The theorem says that an invertible symmetry can be \emph{replaced} by an
involutive one. It does not say that scalar rescaling suffices. If
$\Theta^2=-I$, then $(c\Theta)^2=-|c|^2I$, which can never equal $I$.
Nor must the replacement preserve a prescribed physical time reversal or
antiunitarity in a prescribed inner product.
\end{caution}

\subsubsection{Counterexamples separating the spectral classes}
\begin{example}[Real coefficients do not match Jordan blocks]\label{ex:mismatch}
The matrix
\begin{equation}
 A=J_2(\mathrm{i})\oplus(-\mathrm{i})\oplus(-\mathrm{i})
\end{equation}
has $\chi_A(t)=(t^2+1)^2\in\R[t]$. But the eigenspaces at $\mathrm{i}$ and $-\mathrm{i}$
have dimensions $1$ and $2$. No invertible commuting antilinear map can
interchange them. Thus $A\in\CC\setminus\GG$.
The matrix $J_2(\mathrm i)\oplus J_2(-\mathrm i)$ has the same
characteristic polynomial and admits the commuting involution
that exchanges the two blocks after conjugation. The difference
lies in the two Jordan partitions.
For the diagonalizable case and individual Jordan blocks see
\cite[Secs.~II and IV]{BenderMannheim}. In a direct sum one must
compare the entire partitions at conjugate nonreal eigenvalues.
\end{example}
\begin{example}[Pseudo-Hermitian need not mean real spectrum]
Take $A=\diag(\mathrm{i},-\mathrm{i})$ and
$\eta=\left(\begin{smallmatrix}0&1\\1&0\end{smallmatrix}\right)$.
Then $A^\dagger\eta=\eta A$, but $\spec A=\{\mathrm{i},-\mathrm{i}\}$.
\end{example}
\begin{example}[Real spectrum need not give a positive metric]
$J_2(1)$ has real spectrum and an indefinite reversal metric, but it is
defective. It lies in $\RR\setminus\QQ$.
\end{example}

\subsubsection{Exact input tests for pseudo-Hermiticity}
\label{sec:antilinear-tests}
\paragraph{A direct linear-space test.}
The solutions of $AS=SA^{*}$ form a complex vector space. After finding
a basis $S_1,\ldots,S_k$, an invertible solution exists exactly when
\begin{equation}
 \det\left(\sum_{j=1}^k z_jS_j\right)
 \label{eq:det-intertwiner}
\end{equation}
is not the zero polynomial. A nonzero solution is not enough: it must be
invertible. If an invertible solution exists, \cref{thm:antilinear} supplies
an involution, but the specific solution found by a linear solver need not
itself satisfy $SS^{*}=I$.

\paragraph{A rank criterion with no symmetry matrix as an unknown.}
Column vectorization gives the matrices of two maps on $M_n(\C)$:
\begin{align}
 \mathcal L_0(Z)&=AZ-ZA,&
 L_0&=I\otimes A-A^{\mathsf{T}}\otimes I,\\
 \mathcal L_1(Z)&=AZ-ZA^{*},&
 L_1&=I\otimes A-A^\dagger\otimes I.
\end{align}
Both coefficient matrices have size $n^2\times n^2$.
We specialize the rank criteria for similarity \cite{Fuhrmann,Hoang}
by comparing the Weyr columns directly.
\begin{theorem}[Antilinear-symmetry rank test]\label{thm:rank-antilinear}
\begin{equation}
 \boxed{A\in\GG\iff\rank L_0=\rank L_1.}
 \label{eq:rank-antilinear}
\end{equation}
In particular this test detects mismatched Jordan blocks that ordinary
power traces miss.
\end{theorem}
\begin{proof}
For each eigenvalue $\lambda$ and integer $k\geq1$, let $b_{\lambda,k}$ be
the number of Jordan blocks at $\lambda$ of size at least $k$. Set it equal
to zero for eigenvalues not present. The solution space of
$J_a(\lambda)Z=ZJ_b(\mu)$ has dimension zero when $\lambda\ne\mu$ and
$\min(a,b)$ otherwise. Since
$\min(a,b)=\sum_{k\geq1}\mathbf1_{a\geq k}\mathbf1_{b\geq k}$, we get
\begin{align}
 d_0:=\dim\ker L_0&=\sum_{\lambda,k}b_{\lambda,k}^2,\\
 d_1:=\dim\ker L_1&=\sum_{\lambda,k}b_{\lambda,k}b_{\lambda^{*},k}.
\end{align}
The eigenvalue index runs over a conjugation-closed finite set. Therefore
\begin{equation}
 d_0-d_1=\frac12\sum_{\lambda,k}
        (b_{\lambda,k}-b_{\lambda^{*},k})^2\geq0.
 \label{eq:weyr-defect}
\end{equation}
The ranks agree exactly when all these differences vanish, which is the
matching-Jordan condition in \cref{thm:antilinear}.
\end{proof}
For a general pair put $\nu(A,B)=\dim_\C\{Z:AZ=ZB\}$.
The similarity criterion of \cite[Theorems~2.9.2--2.9.3 in the manuscript]{FriedlandMatrices}
gives
\[
 2\nu(A,B)\leq\nu(A,A)+\nu(B,B),
 \qquad\text{with equality exactly when } A\sim B.
\]
At $B=A^*$ the two self-nullities agree by conjugation.
Thus \eqref{eq:weyr-defect} also computes the deficit in this
inequality up to a factor of two. For related rank criteria see
\cite[Corollary~11.3.2 in the author manuscript]{Fuhrmann} and
\cite[Sec.~3.3.1]{Hoang}.

\paragraph{Encoding the ranks using scalar traces.}
Let $Q_a=L_a^\dagger L_a\succeq0$ for $a=0,1$ and put $m=n^2$. Then
$\rank Q_a=\rank L_a$. For any positive semidefinite $m\times m$ matrix
$Q$, compute $t_k(Q)=\tr(Q^k)$ for $1\leq k\leq m$, and define
\begin{equation}
 e_0(Q)=1,\qquad
 e_j(Q)=\frac1j\sum_{k=1}^j(-1)^{k-1}e_{j-k}(Q)t_k(Q).
 \label{eq:e-newton}
\end{equation}
These are the elementary symmetric functions of the nonnegative
eigenvalues of $Q$. Consequently
\begin{equation}
 \rank Q=\max\{j\in\{0,\ldots,m\}:e_j(Q)>0\}.
\end{equation}
Together with \eqref{eq:rank-antilinear}, this is a finite scalar
mixed-trace criterion for membership in $\GG$. Equivalently,
both $Q_0,Q_1$ must have the same index $r$ for which $e_r>0$ and
$e_{r+1}=0$; the latter condition is omitted if $r=m$.

\begin{caution}
One must compare the ranks encoded by these traces, not require
$\tr Q_0^k=\tr Q_1^k$. Those trace equalities are generally not necessary.
Also this construction tests \emph{complex}-$S$ generalized symmetry.
It does not impose that a symmetry matrix be real or that a real
intertwiner square to $+I$.
\end{caution}
The construction is exact algebraically but can be much larger than the
original eigenproblem. It is not proposed as a numerically superior
alternative to Schur methods.

\section{Real spectra and the positive-metric hierarchy}
\label{sec:real-positive-hierarchy}

We descend the main sequence in the order of \cref{fig:hierarchy},
\[
 \RR\supseteq\Nzero\supseteq\QQ\supseteq\QD
 \supseteq\HH\supseteq\RSym .
\]
First we test reality of the spectrum. The next two steps concern
Jordan blocks. In $\Nzero$ the only possible defects are blocks
of size two at zero. In $\QQ$ every eigenvalue is semisimple.
We then restrict the positive metric to be diagonal and finally
to be the identity. Requiring real entries gives $\RSym$.
\Cref{sec:metric-refinements} collects the strict inclusions and
a separating matrix for each step.

The necessary bound and Schur description below explain what spectral
reality requires. The subsequent Hermite--Sylvester theorem turns that
description into a complete input-trace criterion.

\subsection{A Frobenius norm bound on the skew-Hermitian part}
If $\spec A\subseteq\R$, let $\mu=\tr H/n$ and $H_0=H-\mu I$. Then
\begin{equation}
 \tr G=0,\qquad \tr(HG)=0,\qquad
 \tr G^2\leq\tr H_0^2.\label{eq:variance-bound}
\end{equation}
Indeed $\tr A$ is real, and
\begin{equation}
 \sum_j(\lambda_j-\mu)^2
 =\tr(A-\mu I)^2=\tr H_0^2-\tr G^2\geq0.
\end{equation}
This bound is necessary in every dimension. It is not sufficient once
$n\geq3$, even if the characteristic polynomial is real.

\subsection{Real spectra in Schur form}
Unitary Schur triangularization gives
\begin{equation}
 A=UTU^\dagger,
 \qquad T=D+N,\label{eq:schur}
\end{equation}
where $D$ is diagonal and $N$ is strictly upper triangular. Consequently
\begin{equation}
 \boxed{\spec A\subseteq\R\iff D\text{ is real in a Schur decomposition}.}
\end{equation}
Every diagonal entry of $N$ is zero. Its upper entries are arbitrary complex
numbers; the ones sometimes seen on superdiagonals belong to Jordan form,
not to a general Schur form.

The Hermitian/skew-Hermitian decomposition in this basis is
\begin{equation}
 T=\underbrace{D+\frac{N+N^\dagger}{2}}_{\text{Hermitian}}
 +\underbrace{\frac{N-N^\dagger}{2}}_{\text{skew-Hermitian}}
 \quad(D\text{ real}).\label{eq:schur-skew}
\end{equation}
The two off-diagonal parts are linked: below the diagonal they cancel.
Arbitrarily choosing a Hermitian and a skew-Hermitian matrix does not
guarantee a real spectrum. A strictly upper triangular matrix that is also
skew-Hermitian, or also skew-symmetric, must be zero.

Normal matrices have $N=0$. In the real-spectrum case, a diagonal Schur form is
Hermitian after unitary conjugation. A nonzero $N$ measures nonnormality
in this triangular representation; it does not itself imply a Jordan defect.
An exact criterion for diagonalizability is developed in
\cref{sec:diagonalizability}.

\subsection{Spectral reality and tests for Jordan defects}
\label{sec:hermite}
The Hermite matrix detects nonreal roots and counts distinct
eigenvalues. To locate a matrix further down the sequence we
will also need the sizes of its Jordan blocks. We develop the
polynomial and rank tests for this purpose at the end of this
subsection.

\subsubsection{The Hermite--Sylvester matrix}
Define the symmetric Hankel, or Hermite, matrix
\begin{equation}
 \MM(A)=\bigl(s_{i+j}\bigr)_{0\leq i,j\leq n-1}
 =\begin{pmatrix}
 n&s_1&\cdots&s_{n-1}\\
 s_1&s_2&\cdots&s_n\\
 \vdots&\vdots&\ddots&\vdots\\
 s_{n-1}&s_n&\cdots&s_{2n-2}
 \end{pmatrix}.\label{eq:hermite-matrix}
\end{equation}
The following classical Hermite--Sylvester theorem includes repeated
roots. We give an interpolation proof, following \cite{Nathanson}.
\begin{theorem}[Hermite--Sylvester criterion]\label{thm:hermite}
For every $A\in M_n(\C)$,
\begin{equation}
 \boxed{\spec A\subseteq\R\iff
 s_1,\ldots,s_n\in\R\ \text{and}\ \MM(A)\succeq0.}
 \label{eq:real-spectrum-test}
\end{equation}
The reality conditions make $\MM$ real by Newton identities. Repeated
eigenvalues and nontrivial Jordan blocks are allowed.
\end{theorem}
\begin{proof}
For $c=(c_0,\ldots,c_{n-1})^{\mathsf{T}}\in\R^n$, let
$f(t)=\sum_{j=0}^{n-1}c_jt^j$. Counting eigenvalues with multiplicity,
\begin{equation}
 c^{\mathsf{T}}\MM(A)c=\sum_{\ell=1}^n f(\lambda_\ell)^2.\label{eq:trace-form}
\end{equation}
If all eigenvalues are real, this is nonnegative and all power traces are
real. Conversely, the first $n$ trace conditions imply a real characteristic
polynomial. Suppose it has a nonreal pair $\lambda,\lambda^{*}$, each
of multiplicity $m$. On the set of distinct eigenvalues prescribe the values
$\mathrm{i},-\mathrm{i}$ on this pair and zero on all other eigenvalues. Lagrange interpolation
provides a polynomial of degree less than the number of distinct roots,
hence at most $n-1$. Its coefficients are real: conjugating the coefficients
produces a polynomial taking the same prescribed values, so uniqueness of
interpolation makes the two polynomials identical. For this choice,
\eqref{eq:trace-form} is $m \mathrm{i}^2+m(-\mathrm{i})^2=-2m<0$, a contradiction.
\end{proof}
This is a classical theorem, not a new criterion. A short proof using
interpolation is given in \cite{Nathanson}.

\begin{caution}[The scalar case]
For $n=1$, $\MM=[1]$ contains no information about $A$. The separate
condition $s_1\in\R$ is essential. Keeping the first $n$ trace-reality
conditions in \eqref{eq:real-spectrum-test} avoids this edge-case ambiguity.
\end{caution}

\subsubsection{Rank, signature, and repeated eigenvalues}
Let $\zeta_1,\ldots,\zeta_r$ be the distinct eigenvalues with multiplicities
$m_1,\ldots,m_r$, and set
\begin{equation}
 V_{ja}=\zeta_a^j\quad(0\leq j\leq n-1),\qquad
 \MM=V\diag(m_1,\ldots,m_r)V^{\mathsf{T}}.
\end{equation}
The rectangular Vandermonde matrix $V$ has column rank $r$, and $V^{\mathsf{T}}$
has row rank $r$. The composition on the right therefore has rank $r$.
In particular
\begin{equation}
 \boxed{\rank\MM=\#\{\text{distinct eigenvalues of }A\}.}
 \label{eq:moment-rank}
\end{equation}
This identity holds even when $\MM$ has nonreal entries
\cite[Theorem~2(a)]{HornLopatin}.

When $\chi_A$ is real, interpolation identifies the nonzero part of the
quadratic form with one positive square for each distinct real root and
one positive and one negative square for each distinct conjugate pair.
Indeed $z=u+\mathrm{i}v$ on a pair contributes $2m\operatorname{Re}(z^2)
=2m(u^2-v^2)$. If $r_{\R}$ is the number of distinct real roots and $c$ the
number of distinct nonreal conjugate pairs, the inertia of $\MM$ is
\begin{equation}
 (n_+,n_-,n_0)=(r_{\R}+c,\ c,\ n-r_{\R}-2c).
\end{equation}
Under the same real-coefficient hypothesis, $\MM\succ0$ is
equivalent to $n$ distinct real eigenvalues. A singular
$\MM\succeq0$ signals repeated real roots. Its rank does not
distinguish semisimple repetitions from Jordan defects.

\subsubsection{Polynomial inequalities rather than a matrix inequality}
A real symmetric matrix is positive semidefinite precisely when
\emph{all principal minors} are nonnegative. This turns
\eqref{eq:real-spectrum-test} into finitely many polynomial inequalities in
the traces. Checking only leading principal minors with non-strict
inequalities is not sufficient. For example $\diag(0,-1)$ has leading
principal minors zero but is not positive semidefinite. For positive
\emph{definiteness}, strict positivity of all leading principal minors is
sufficient and necessary.

\subsubsection{Exact two-by-two conditions}
Assume $s_1,s_2\in\R$ and let $B=A-(s_1/2)I$. Then
\begin{equation}
 \chi_B(t)=t^2-\frac{\tr B^2}{2},\qquad
 \boxed{\spec A\subseteq\R\iff\tr B^2\geq0.}
\end{equation}
For $A=H+\mathrm{i}G$, using Pauli matrices with real coefficient vectors,
\begin{equation}
 H=h_0I+\bm h\cdot\bm\sigma,\qquad
 G=g_0I+\bm g\cdot\bm\sigma,
\end{equation}
the equivalent complete conditions are
\begin{equation}
 g_0=0,\qquad \bm h\cdot\bm g=0,\qquad |\bm h|^2\geq|\bm g|^2.
\end{equation}
They give $\lambda_\pm=h_0\pm\sqrt{|\bm h|^2-|\bm g|^2}$.

\subsubsection{Exact three-by-three conditions}
Require $s_1,s_2,s_3\in\R$. Put
\begin{equation}
 \mu=s_1/3,\quad B=A-\mu I,\quad
 p=\tr B^2,\quad q=\tr B^3.
\end{equation}
Newton identities give
\begin{equation}
 \chi_B(t)=t^3-\frac p2t-\frac q3,\qquad \tr B^4=\frac{p^2}{2}.
\end{equation}
Consequently
\begin{equation}
 \MM(B)=\begin{pmatrix}3&0&p\\0&p&q\\p&q&p^2/2\end{pmatrix},\qquad
 \det\MM(B)=\frac{p^3}{2}-3q^2.
\end{equation}
Its positive semidefiniteness is exactly
\begin{equation}
 \boxed{p^3\geq6q^2.}\label{eq:cubic-test}
\end{equation}
To check sufficiency directly, this inequality implies $p\geq0$. The three
one-by-one minors are nonnegative; the two-by-two principal minors are
$3p$, $p^2/2$, and $p^3/2-q^2$, all nonnegative. The determinant is
nonnegative as well. Equivalently, the depressed cubic has nonnegative
discriminant. Strict inequality yields distinct real roots. Equality allows
either diagonalizable repetitions or defects; it does not decide between them.

For $H_0=H-\mu I$, the three trace-reality equations and the quantities
entering \eqref{eq:cubic-test} can be written as
\begin{align}
 \tr G&=0,&\tr(HG)&=0,&3\tr(H^2G)-\tr G^3&=0,\\
 p&=\tr H_0^2-\tr G^2,&
 q&=\tr H_0^3-3\tr(H_0G^2).
\end{align}
For example eigenvalues $2,-1+\mathrm{i},-1-\mathrm{i}$ give real first three traces,
$p=4>0$, and $q=12$. They violate \eqref{eq:cubic-test}; second-order
bounds and coefficient reality alone are not enough.

\subsubsection{An explicit four-by-four extension}
For $s_1,\ldots,s_4\in\R$, center $B=A-(s_1/4)I$ and put
$u_k=\tr B^k$. Then
\begin{align}
 \chi_B(t)&=t^4-\frac{u_2}{2}t^2-\frac{u_3}{3}t
       +\frac{u_2^2}{8}-\frac{u_4}{4},\\
 u_5&=\frac56u_2u_3,\qquad
 u_6=\frac34u_2u_4+\frac13u_3^2-\frac18u_2^3.
\end{align}
An exact trace test is the positive semidefiniteness of
\begin{equation}
 \begin{pmatrix}
 4&0&u_2&u_3\\0&u_2&u_3&u_4\\
 u_2&u_3&u_4&5u_2u_3/6\\
 u_3&u_4&5u_2u_3/6&3u_2u_4/4+u_3^2/3-u_2^3/8
 \end{pmatrix}.\label{eq:quartic-hermite}
\end{equation}
This avoids an unwieldy list of expanded inequalities. For degree four and
higher a nonnegative discriminant alone is not sufficient: two nonreal
conjugate pairs can also give a positive discriminant. For example,
$(t^2+1)(t^2+4)$ has no real roots but has positive discriminant.

\subsubsection{Detecting Jordan defects without computing eigenvalues}
\label{sec:diagonalizability}
The next two tests apply to arbitrary complex matrices.
After establishing spectral reality, we use them to distinguish
the Jordan structures of $A$ and $A^2$.

\paragraph{Why ordinary power traces cannot suffice.}
The matrices $0_2$ and
$N_2=\left(\begin{smallmatrix}0&1\\0&0\end{smallmatrix}\right)$ have
identical traces of every positive power. The former is diagonalizable and
the latter is not. More generally all power traces depend only on the
eigenvalues and their algebraic multiplicities, not on the Jordan partitions.
A complete diagonalizability test must therefore use additional information.

\paragraph{Minimal polynomial and square-free reduction.}
Let $m_A$ be the monic polynomial of least degree annihilating $A$. If the
largest Jordan block at $\lambda$ has size $d_\lambda$, then
\begin{equation}
 m_A(t)=\prod_{\lambda\in\spec A}(t-\lambda)^{d_\lambda}.
\end{equation}
Indeed, on a Jordan block of size $m$ at $\lambda$, a polynomial
annihilates the block exactly when it is divisible by
$(t-\lambda)^m$. Thus $A$ is diagonalizable over $\C$ exactly
when $m_A$ is square-free. The following test avoids constructing
$m_A$ explicitly.

Horn and Lopatin recover the same polynomial from moments and test its annihilation \cite[Theorem~4]{HornLopatin}. The proof here uses polynomial divisibility. See also \cite{Winitzki,Weigert}.
\begin{theorem}[Square-free characteristic test]\label{thm:q-test}
Taking the greatest common divisor to be monic, define
\begin{equation}
 q_A(t)=\frac{\chi_A(t)}{\gcd(\chi_A,\chi_A')}.
 \label{eq:square-free}
\end{equation}
Then
\begin{equation}
 \boxed{A\text{ is diagonalizable over }\C\iff q_A(A)=0.}
\end{equation}
\end{theorem}
\begin{proof}
If $\chi_A=\prod_\lambda(t-\lambda)^{m_\lambda}$, its gcd with its derivative
is $\prod_\lambda(t-\lambda)^{m_\lambda-1}$ in characteristic zero.
Hence $q_A=\prod_\lambda(t-\lambda)$ has only simple roots. If $A$ is
diagonalizable, $q_A(A)$ vanishes on every eigenspace and hence on $\C^n$.
Conversely $q_A(A)=0$ implies $m_A\mid q_A$, so $m_A$ has only simple roots.
Equivalently, on a Jordan block of size at least two the first superdiagonal
of $q_A(J_m(\lambda))$ is $q_A'(\lambda)\ne0$.
\end{proof}
This is a standard polynomial criterion, explicitly stated in
\cite[Sec.~4.6, Theorem~2]{Winitzki}. Exact minimal-polynomial/gcd algorithms
adapted to PT-invariant systems are developed in \cite{Weigert}.

The gcd is obtained by Euclidean polynomial division, with no root finding.
The characteristic coefficients can first be computed from power traces
using \eqref{eq:newton}. Evaluating $q_A$ at $A$ supplies the Jordan information that
the characteristic polynomial alone cannot give.

\begin{example}[An entirely algebraic computation]
If $\chi_A=t^3-3t+2$, then $\chi_A'=3t^2-3$ and
\begin{align}
 \chi_A&=\frac t3\chi_A'+(-2t+2),\\
 \chi_A'&=-\frac32(t+1)(-2t+2).
\end{align}
The monic gcd is $t-1$, giving $q_A=t^2+t-2$. Such an $A$ is diagonalizable
exactly when $A^2+A-2I=0$. This computation never needed its eigenvalues.
\end{example}

\paragraph{A mixed-trace Gram-rank criterion.}
Define
\begin{equation}
 \Gram(A)=\left[\tr\bigl((A^i)^\dagger A^j\bigr)\right]_{i,j=0}^{n-1}.
 \label{eq:power-gram}
\end{equation}
For complex coefficients $c_j$ and $f(t)=\sum_jc_jt^j$,
\begin{equation}
 c^\dagger\Gram(A)c=\fnorm{f(A)}^2.
\end{equation}
Thus $\Gram$ is always Hermitian positive semidefinite. It is the ordinary
Gram matrix of the vectors $\vect(I),\vect(A),\ldots,\vect(A^{n-1})$.
If $d=\deg m_A$, the first $d$ powers are linearly independent and every
higher power belongs to their span. Hence
\begin{equation}
 \rank\Gram=\dim_\C\Span\{I,A,\ldots,A^{n-1}\}=\deg m_A.
\end{equation}
Both rank identities appear in \cite[Theorems~2(a) and 7(b)]{HornLopatin}.
See also \cite[Sec.~3.3.2]{Hoang}. Comparing the last display with
\eqref{eq:moment-rank} gives the following test.
\begin{theorem}[Two-rank diagonalizability test]\label{thm:rank-diag}
For every complex matrix,
\begin{equation}
 \boxed{A\text{ diagonalizable}\iff\rank\Gram(A)=\rank\MM(A).}
\end{equation}
\end{theorem}
\begin{proof}
If there are $r$ distinct eigenvalues, then
$\deg m_A=\sum_\lambda d_\lambda\geq r$. Equality holds exactly when every
$d_\lambda=1$, which is diagonalizability.
\end{proof}
Horn and Lopatin work over $\C$ throughout. Their moment matrix
counts distinct eigenvalues and their Gram matrix measures the
degree of the minimal polynomial. The two conventions for the
complex inner product transpose the Gram matrix and preserve its rank.
Hoang gives the comparison using vectorized powers and the trace
Hankel matrix \cite[Sec.~3.3.2, pp.~62--63]{Hoang}.

\subsection{Nonnegativity in a nondegenerate Hermitian form}
\label{sec:Nzero-test}
For the first restriction within $\RR$, allow the Hermitian
form to vary with $A$ and require its product with $A$ to be
positive semidefinite. Thus
\begin{equation}
 \Nzero=\{A:\eta A\succeq0\text{ for some invertible }\eta=\eta^\dagger\}.
 \label{eq:Nzero-form}
\end{equation}
Here $\eta$ may be indefinite. The inequality includes Hermiticity
of $\eta A$, so $A^\dagger\eta=\eta A$. The subscript $0$ marks
the only eigenvalue at which a nontrivial Jordan block can occur.

The Jordan and square conditions occur in
\cite[Theorem~4.1]{HongHornProduct} for a product with a positive
semidefinite factor. Here a quotient-space argument also constructs
an invertible form. For a prescribed form see
\cite[Theorem~2.2]{JanseNonnegative}.
\begin{proposition}[Jordan blocks permitted by nonnegativity]
\label{prop:Nzero-jordan}
A matrix belongs to $\Nzero$ exactly when it is similar to
\[
 \Lambda\oplus N_2^{\oplus k},\qquad
 \Lambda\text{ real diagonal},\qquad N_2=J_2(0).
\]
Either summand may be absent. In particular $\Nzero\subseteq\RR$.
\end{proposition}
\begin{proof}
For $A\in\Nzero$ put $B=(\eta A)^{1/2}$. Then
\[
 \ker B=\ker A,\qquad BA=(B\eta^{-1}B)B.
\]
The kernel equality follows from $B^2=\eta A$, since $B$ is
positive semidefinite and $\eta$ is invertible. The second
identity shows that $\operatorname{ran}B$ is invariant under
$B\eta^{-1}B$. The map $[x]\mapsto Bx$ is an isomorphism from
$\C^n/\ker A$ onto that range and intertwines the induced
operator with the restriction of the Hermitian matrix
$B\eta^{-1}B$. The quotient operator is therefore diagonalizable
with real spectrum. On a nonzero-eigenvalue block $A$ is
invertible, so the block is unchanged in the quotient. Each
Jordan chain at zero loses its first vector. Thus every nonzero
eigenvalue is real and semisimple, and the zero blocks have size
at most two.

Conversely, on each real scalar block $[\lambda]$ choose the form
$[1]$ for $\lambda\geq0$ and $[-1]$ otherwise. On $N_2$ use
$\left(\begin{smallmatrix}0&1\\1&0\end{smallmatrix}\right)$,
whose product with $N_2$ is $\diag(0,1)$. If $A=VJV^{-1}$, the
direct sum $\eta_J$ of these forms gives
$\eta=(V^{-1})^\dagger\eta_J V^{-1}$ and
$\eta A=(V^{-1})^\dagger\eta_J J V^{-1}\succeq0$.
\end{proof}

To compare the product criterion directly, put $P=\eta A$.
Then $A^\dagger=P\eta^{-1}$ with $P\succeq0$ and
$\eta^{-1}$ Hermitian. By \cite[Theorem~4.1]{HongHornProduct},
a product of a positive semidefinite matrix and a Hermitian matrix
has precisely the displayed Jordan structure, equivalently its
square is diagonalizable with nonnegative spectrum. Taking the
adjoint preserves that structure. In the reverse direction the
block construction above ensures that the form is invertible even
at zero. An arbitrary Hermitian factor in a product need not be
invertible.

\subsubsection{Polynomial and trace tests}
Compute $q_A$ by \eqref{eq:square-free} and set $R_A=q_A(A)$.
Once spectral reality is known, the allowed defect at zero means
precisely that $\operatorname{ran}R_A\subseteq\ker A$.

The polynomial condition follows from \cref{prop:Nzero-jordan}. The trace test combines the square criterion of \cite{HongHornProduct} with the two ranks in \cite{HornLopatin}.
\begin{proposition}[One extra factor at zero]\label{prop:Nzero-test}
For every complex matrix,
\begin{equation}
 \boxed{A\in\Nzero\quad\Longleftrightarrow\quad
 A\in\RR\ \text{and}\ A q_A(A)=0.}
 \label{eq:Nzero-test}
\end{equation}
Equivalently, using only ordinary and mixed power traces,
\begin{equation}
 A\in\Nzero\quad\Longleftrightarrow\quad
 \begin{cases}
 s_1,\ldots,s_n\in\R,\quad \MM(A)\succeq0,\\
 \rank\Gram(A^2)=\rank\MM(A^2).
 \end{cases}
 \label{eq:Nzero-trace-test}
\end{equation}
\end{proposition}
\begin{proof}
The polynomial $tq_A(t)$ has a simple root at each nonzero eigenvalue
and a double root at zero if zero occurs. Hence $m_A\mid tq_A$
allows exactly the blocks in \cref{prop:Nzero-jordan} once
$\spec A\subseteq\R$. A root of $tq_A$ outside the spectrum is immaterial.

For the trace version, write a Jordan block as $\lambda I+N$.
Its square differs from $\lambda^2 I$ by $N(2\lambda I+N)$.
For $\lambda\ne0$ the second factor is invertible and commutes with $N$,
so the nilpotency index is unchanged. At zero the square is
diagonalizable precisely when $N^2=0$. Thus, within $\RR$, membership
in $\Nzero$ is equivalent to diagonalizability of $A^2$. Distinct
eigenvalues $\lambda$ and $-\lambda$ may coalesce on squaring, but
their blocks remain a direct sum. Apply \cref{thm:hermite} to $A$ and
\cref{thm:rank-diag} to $A^2$. In the second test the entries are
$\tr((A^{2i})^\dagger A^{2j})$ and $s_{2(i+j)}$, respectively.
\end{proof}

For $J_2(0)$ and $J_2(1)$ the residual $R_A$ is the same
nonzero matrix $N_2$. Multiplication by $A$ gives zero for
$J_2(0)$ and $N_2$ for $J_2(1)$. The block $J_3(0)$ also fails
the test, since $AR_A=J_3(0)^2\ne0$. Spectral reality must be
checked on $A$ itself. For instance $\mathrm i I$ satisfies
$AR_A=0$ and has diagonalizable square, yet lies outside $\RR$.

\paragraph{Bosonic Bogoliubov--de Gennes dynamics.}\label{phys:bosons}
The restriction on defects at zero has a direct energy interpretation.
For $m$ bosonic modes let
$\Psi=(a_1,\ldots,a_m,a_1^\dagger,\ldots,a_m^\dagger)^{\mathsf T}$.
Up to a constant, a homogeneous quadratic Hamiltonian has the form
\cite[Sec.~3.1]{KondoMagnons}
\[
 \widehat H=\tfrac12\Psi^\dagger W\Psi,\qquad
 W=\begin{pmatrix}h&\Delta\\\Delta^*&h^*\end{pmatrix},
 \qquad h=h^\dagger,\qquad \Delta=\Delta^{\mathsf T}.
\]
The commutators $[a_i,a_j^\dagger]=\delta_{ij}$ and $[a_i,a_j]=0$
give $[a_i,a_j^\dagger a_k^\dagger]=
\delta_{ij}a_k^\dagger+\delta_{ik}a_j^\dagger$. The two terms give
equal contributions because $\Delta$ is symmetric. Reordering
$a_j a_k^\dagger$ in the lower diagonal block likewise doubles the
contribution of $h$, up to a constant in $\widehat H$. Hence
\[
 [a_i,\widehat H]=\sum_j(h_{ij}a_j+\Delta_{ij}a_j^\dagger),\qquad
 [a_i^\dagger,\widehat H]=-[a_i,\widehat H]^\dagger .
\]
In units with $\hbar=1$, the Heisenberg equations become
\[
 \mathrm i\dot\Psi=D\Psi,\qquad D=\Sigma_z W,\qquad
 \Sigma_z=\diag(I_m,-I_m),\qquad
 \Sigma_x=\begin{pmatrix}0&I_m\\I_m&0\end{pmatrix}.
\]
Since $W=W^\dagger$, we have $D\Sigma_z=\Sigma_zD^\dagger$.
The real symmetric involution $\Sigma_z$ puts $D$ in $\JS$ for
every energy form. The doubling of the variables imposes a further
constraint. The identities $\Sigma_xW^*\Sigma_x=W$ and
$\Sigma_x\Sigma_z\Sigma_x=-\Sigma_z$ imply $\Sigma_xD^*\Sigma_x=-D$,
so $\Sigma_xK$ \emph{anticommutes} with the generator.

If $W\succeq0$, the identity $\Sigma_zD=W$ places $D$ in $\Nzero$
by \eqref{eq:Nzero-form}. Thus only blocks $J_2(0)$ can be
defective, in agreement with the random-phase approximation result
of \cite[Proposition~7]{NakadaRPA}. If $W\succ0$, then
\[
 D^\dagger W=WD=W\Sigma_z W,\qquad
 W^{1/2}D W^{-1/2}=W^{1/2}\Sigma_z W^{1/2}.
\]
The right side of the similarity is Hermitian, so $D\in\QQ$.

For the amplifier \eqref{eq:amplifier}, $W_\gamma=ZB_\gamma$
has diagonal entries $1$, off-diagonal entries $\gamma$ and eigenvalues
$1\pm\gamma$. At $|\gamma|=1$ it has rank one and $B_\gamma^2=0$
with $B_\gamma\ne0$, realizing $\Nzero\setminus\QQ$. A singular
energy form can also give a semisimple zero. For instance
$W=\diag(0,1,0,1)$ gives $D=\diag(0,1,0,-1)$. The next step in the
hierarchy asks whether \emph{some} positive definite metric exists.

\subsection{Quasi-Hermiticity and positive metrics}
\label{sec:metrics}
The step from $\Nzero$ to $\QQ$ removes the last possible
defect, a Jordan block of size two at zero. The positivity
condition changes as well. In $\Nzero$ the product $\eta A$
is positive semidefinite and $\eta$ can be indefinite. In $\QQ$
the metric $\eta$ itself is positive definite, while the Hermitian
matrix $\eta A$ may be indefinite.

\subsubsection{Semidefinite intertwiners and geometric multiplicity at real eigenvalues}
\label{sec:DH-rank}
The criterion and the eigenvector and block arguments below are due to
Drazin and Haynsworth \cite[Theorem~1, pp.~449--450]{DrazinHaynsworth}.
They credit earlier work for the full-rank case. See \cref{sec:contribution-DH}.
To see why strict positivity matters, consider a positive
semidefinite intertwiner $S$ in the equation $AS=SA^\dagger$.
Define the total geometric multiplicity at real eigenvalues by
\begin{equation}
 g_{\R}(A)=\sum_{\lambda\in\spec A\cap\R}\dim_{\C}\ker(A-\lambda I).
\end{equation}
The subscript $\R$ restricts the eigenvalues. The associated
eigenvectors may have complex entries. For $1\le m\le n$, the exact
classical criterion is
\begin{equation}
 \boxed{g_{\R}(A)\ge m\quad\Longleftrightarrow\quad
 \exists S=S^\dagger\succeq0:\ \rank S=m,\quad AS=SA^\dagger.}
 \label{eq:DH-rank}
\end{equation}
Consequently $g_{\R}(A)$ is the maximum feasible rank, allowing $S=0$.
For the forward implication, choose $m$ independent eigenvectors at real
eigenvalues, put them in $X$ with $AX=XD$, and set $S=XX^\dagger$.
Conversely write $S=PNP^\dagger$, where $P$ is invertible and
$N=\diag(I_m,0)$. For $B=P^{-1}AP$, the equation $BN=NB^\dagger$
forces
\begin{equation}
 B=\begin{pmatrix}B_{11}&B_{12}\\0&B_{22}\end{pmatrix},
 \qquad B_{11}=B_{11}^\dagger.
\end{equation}
An orthonormal eigenbasis of $B_{11}$ lifts via
$u\mapsto P\binom{u}{0}$ to $m$ independent eigenvectors
of $A$ at real eigenvalues. Thus the maximum feasible rank counts
the Jordan blocks at real eigenvalues, each block contributing one
regardless of its size.

At $m=n$ the matrix $S$ is positive definite, and $\eta=S^{-1}$
satisfies $A^\dagger\eta=\eta A$. This is the positive metric
used below. At smaller rank the compression is Hermitian but
$B_{22}$ is unrestricted.
For example, $A=\diag(0,\mathrm{i})$, $S=\diag(1,0)$ satisfy $AS=0$ without
a real spectrum. A single Jordan block of size at least two at a
real eigenvalue has feasible rank one and no positive-definite
intertwiner. In particular, a singular $S\succeq0$ certifies
a lower bound on the number of independent eigenvectors at real eigenvalues.

A related borderline certificate uses a feasible $S$ of rank
$n-1$. Either $\tr A\in\R$ or $\det A\in\R\setminus\{0\}$
then guarantees $A\in\RR$ by
\cite[Corollary~2, p.~450]{DrazinHaynsworth}. The sum or the
nonzero product fixes the one remaining eigenvalue. This argument
requires the rank certificate for $S$ in addition to the scalar
test. The nonzero determinant qualification is essential, as
$\diag(0,\mathrm{i})$ demonstrates. For the imaginary-axis and
unit-circle variants and an explicit rank-one family see
\cref{sec:contribution-DH}.

\subsubsection{Positive metrics and diagonalizability}
\begin{theorem}[Quasi-Hermiticity]\label{thm:quasi}
For $A\in M_n(\C)$ the following four conditions are equivalent.
Each characterizes membership in $\QQ$.
\begin{enumerate}[label=(\roman*)]
\item $A$ is diagonalizable and $\spec A\subseteq\R$;
\item $A^\dagger\eta=\eta A$ for a Hermitian positive-definite matrix $\eta$;
\item $A$ is similar to a Hermitian matrix;
\item $A=F^{-1}hF$ with $F=F^\dagger>0$ and $h=h^\dagger$.
\end{enumerate}
\end{theorem}
\begin{proof}
If $A=VDV^{-1}$ with $D$ real diagonal, put
\begin{equation}
 \eta=(V^{-1})^\dagger V^{-1}>0.
 \label{eq:metric-construction}
\end{equation}
Then both $A^\dagger\eta$ and $\eta A$ equal
$(V^{-1})^\dagger D V^{-1}$. Starting from (ii), take $F=\eta^{1/2}$.
The matrix $h=FAF^{-1}$ satisfies
\begin{equation}
 h^\dagger=F^{-1}A^\dagger F=FAF^{-1}=h.
\end{equation}
Hermitian matrices are diagonalizable with real eigenvalues, and these
properties are invariant under similarity. Thus (iv) implies
(iii), which implies (i).
\end{proof}

The full-rank case of \cite[Theorem~1]{DrazinHaynsworth} already gives
this finite-dimensional positive-metric characterization. Its authors
explicitly credit earlier work.
The same characterization is explicit in \cite[Corollary~8, pp.~1127--1128]{Carlson}.
The classical symmetrization and factorization viewpoint is also summarized
in \cite[pp.~176--177]{Taussky1968} and \cite[Sections~3--4]{Taussky1972};
see \cref{sec:Taussky-surveys}. Its later quantum-mechanical formulations include \cite{Scholtz,MostafII,MostafIII}.
Finite-dimensional positivity already gives a uniform positive lower
bound. For an eigenvector matrix $V$ and unit weights, our convention
in \eqref{eq:metric-construction} gives the metric $(VV^\dagger)^{-1}$.
The similarity is time independent. Time-dependent changes of
Schr\"odinger frame as in \cite{MostafIII} pose a separate question.
A later polar-decomposition proof is given in
\cite[Section~2]{MostafMetric2008}; this is another established
derivation of the same finite-dimensional equivalence.
A positive semidefinite matrix with a
nontrivial kernel is \emph{not} a substitute for the invertible positive
metric in this theorem.

The corresponding inner product is $\langle u,v\rangle_\eta=u^\dagger\eta v$.
In the Hermitian decomposition \eqref{eq:hermitian-parts}, the metric equation
has the useful form
\begin{equation}
 [H,\eta]=\mathrm{i}\{G,\eta\}.\label{eq:metric-comm-anti}
\end{equation}
For a given $A$ this is linear in the unknown Hermitian $\eta$, with the
additional convex requirement $\eta>0$.

\subsubsection{From the defect at zero to a complete eigenbasis}
By \cref{prop:Nzero-jordan,thm:quasi}, the case $k=0$ in the
Jordan form for $\Nzero$ is precisely $\QQ$. In fact, on
$\Nzero$ the rank of $R_A=q_A(A)$ counts the size-two blocks at
zero. On a scalar block $q_A$ vanishes. On each copy of $N_2$
we have $q_A(N_2)=q_A'(0)N_2$, of rank one since zero is then
a simple root of $q_A$. Ranks add across the Jordan blocks, so
\[
 \rank R_A=k=\rank A-\rank A^2=n-g_{\R}(A)\qquad(A\in\Nzero).
\]
Each $N_2$ loses one rank on squaring and contributes only one
independent eigenvector in two dimensions. All scalar blocks
contribute zero to the rank difference. The count by rank loss
also appears in \cite[Theorem~2.1]{HongHornProduct}. Equivalently,
\eqref{eq:DH-rank} gives $n-k$ as the maximum rank of a
positive semidefinite intertwiner $S$.
Combining \cref{prop:Nzero-test,thm:q-test,thm:quasi} gives the
two successive tests after spectral reality has been established.
\begin{equation}
 \boxed{\text{For } A\in\RR,\quad
 (A\in\Nzero\iff AR_A=0),\qquad (A\in\QQ\iff R_A=0).}
 \label{eq:successive-residual-tests}
\end{equation}
In particular $\QQ\subseteq\Nzero$, and the two classes agree
for invertible matrices. More generally, for each $c\in\R\setminus\{0\}$,
\[
 \Nzero\cap(\Nzero+cI)=\QQ .
\]
A defect in the intersection would have to occur at both $0$ and
$c$. Conversely a real shift preserves diagonalizability and
reality of the spectrum.

\paragraph{A criterion using only traces.}
Apply \cref{thm:rank-diag} to $A$ itself in place of $A^2$ in
\eqref{eq:Nzero-trace-test}. With \cref{thm:quasi} this gives
\begin{equation}
 \boxed{
 A\in\QQ\iff
 \begin{cases}
 s_1,\ldots,s_n\in\R,\\
 \MM(A)\succeq0,\\
 \rank\Gram(A)=\rank\MM(A).
 \end{cases}}
 \label{eq:Q-trace-test}
\end{equation}
The entries of $\Gram(A)$ may change under nonunitary similarity,
but its rank is the similarity invariant $\deg m_A$.
The moment matrix $\MM(A)$ tests the spectrum. The metric $\eta$
defines the inner product in which $A$ is self-adjoint. Both have
size $n$, and $\MM(A)$ can be singular even when $\eta>0$ exists.

For example, $0_2$ and $N_2$ both have
$\MM=\diag(2,0)$. Their power Gram matrices are $\diag(2,0)$ and
$\diag(2,1)$, respectively, so the rank comparison separates them immediately. Both
matrices belong to $\Nzero$, and only $0_2$ belongs to $\QQ$.

\subsubsection{All positive metrics for a diagonalizable real-spectrum matrix}
Suppose $A=VDV^{-1}$ and $D$ is real diagonal. Multiplying the metric equation
by $V^\dagger$ on the left and $V$ on the right gives
\begin{equation}
 [D,W]=0,\qquad W=V^\dagger\eta V.
\end{equation}
Consequently all positive metrics are
\begin{equation}
 \boxed{\eta=(V^{-1})^\dagger W V^{-1},\quad W=W^\dagger>0,\quad [D,W]=0.}
 \label{eq:all-metrics}
\end{equation}
For distinct eigenvalues, $W=\diag(w_1,\ldots,w_n)$ with $w_j>0$, giving an
$n$-parameter cone of metrics. With real eigenvalue multiplicities $m_a$,
$W$ is an arbitrary positive Hermitian block on each eigenspace, of total
real dimension $\sum_a m_a^2$.
The same metric-cone dimension is given for self-adjoining pencils in
\cite[Theorem~4.5]{Huhtanen2025}; its computational formulation is discussed
in \cref{sec:Huhtanen-contribution}.
The formulas in \cite[Eqs.~(4.7)--(4.10)]{WangIJTP},
\cite[Eqs.~(2.10), (3.9)]{WangRSTA} and
\cite[Eqs.~(3.12)--(3.16)]{WangChiaZhang} describe positive metrics
in the strict real-spectrum region. In particular the $u,v$ family
in \cite{WangRSTA} exhibits the two positive eigenvector weights.
A nontrivial exceptional point admits no positive metric. The scalar
case requires a separate parametrization.

\paragraph{The commutant of an equivalent Hermitian matrix.}
\label{sec:metric-commutant}
The same metric family has the invariant description
\cite[Section~3, Eq.~(14)]{MostafMetric2008}.
Fix one positive metric $\eta_0$, put
$\rho=\eta_0^{1/2}$ and $h=\rho A\rho^{-1}=h^\dagger$.
Then
\begin{equation}
 \boxed{\eta=\rho S\rho,\qquad S=S^\dagger>0,\qquad [S,h]=0.}
 \label{eq:metric-commutant}
\end{equation}
Indeed, writing $A=\rho^{-1}h\rho$ gives
\[
 A^\dagger\eta-\eta A=\rho(hS-Sh)\rho.
\]
Congruence by $\rho$ preserves positivity, and the inverse
correspondence is $S=\rho^{-1}\eta\rho^{-1}$.
Thus this is a bijection between positive metrics for $A$
and the positive cone of the Hermitian commutant of $h$.
In an orthonormal eigenbasis of $h$ it becomes
\eqref{eq:all-metrics}, with the same dimension $\sum_a m_a^2$.
This is a known parametrization with a direct verification here,
not an additional class or a new metric-existence result.
For a bounded operator on a Hilbert space the commutant argument
applies to bounded positive metrics with bounded inverses. The
eigenvector formula \eqref{eq:all-metrics} additionally requires a
bounded, boundedly invertible eigenbasis map. Completeness of the
eigenvectors alone does not supply such a map.

\subsubsection{Connection with the Schur decomposition}
Let $A=UTU^\dagger$. The change of metric coordinates
$M=U^\dagger\eta U$ gives
\begin{equation}
 A^\dagger\eta=\eta A\iff T^\dagger M=MT.
\end{equation}
If $T=VDV^{-1}$ with $D$ real diagonal, then $M=(V^{-1})^\dagger V^{-1}$ works.
Thus the strictly upper triangular part of a real-spectrum Schur matrix can
be removed by a general similarity precisely when the matrix is
diagonalizable. A unitary change alone cannot remove nonnormality.

\begin{example}[A nonzero Schur entry and a positive metric]
Let $T=\left(\begin{smallmatrix}a&z\\0&b\end{smallmatrix}\right)$ with
$a,b\in\R$, $a\ne b$. With $r=z/(b-a)$,
\begin{equation}
 V=\begin{pmatrix}1&r\\0&1\end{pmatrix},\quad
 T=V\diag(a,b)V^{-1},\quad
 M=\begin{pmatrix}1&-r\\-r^{*}&1+|r|^2\end{pmatrix}>0.
\end{equation}
Indeed $\det M=1$. If $a=b$ and $z\ne0$, the Jordan defect prevents any
positive metric. A diverging formula for this particular metric at a
collision should not be mistaken for a general normalization-independent
statement about all metrics.
\end{example}

\subsection{Positive diagonal metrics in the given basis}
\label{sec:QD-test}
Among the positive metrics in \eqref{eq:all-metrics}, we now
seek one that is diagonal in the original basis. This defines
\begin{equation}
 \QD=\{A:A^\dagger D=DA\text{ for some diagonal }D>0\}.
 \label{eq:QD-definition}
\end{equation}
Thus $\QD\subseteq\QQ$. The condition is equivalent to making
$A$ Hermitian by a positive diagonal change of coordinates.

Diagonal similarity to a Hermitian matrix is studied in \cite{HMSDiagonal}. The orbit and complex-symmetry identities follow directly from the metric equation.
\begin{proposition}[Diagonal similarity and unitary changes of basis]
\label{prop:QD-orbits}
In every dimension,
\begin{equation}
 \QD=\bigcup_{\substack{F>0\\ F\ \mathrm{diagonal}}} F^{-1}\HH F,
 \qquad \QQ=\bigcup_{U\in U(n)}U\QD U^\dagger,
 \qquad \QD\cap\CSym=\RSym.
 \label{eq:diagonal-metric-orbits}
\end{equation}
\end{proposition}
\begin{proof}
If $A^\dagger D=DA$, taking $F=D^{1/2}$ makes $FAF^{-1}$
Hermitian by \cref{thm:quasi}. Conversely, if $FAF^{-1}$ is
Hermitian with $F>0$ diagonal, then $D=F^2$ is a diagonal
metric for $A$.

For $A\in\QQ$, unitarily diagonalize a positive metric as
$\eta=UDU^\dagger$. Then $B=U^\dagger AU$ satisfies
$B^\dagger D=DB$, giving $B\in\QD$. The reverse inclusion
follows from $\QD\subseteq\QQ$ and unitary invariance of $\QQ$.

If $A\in\QD\cap\CSym$, then $d_i a_{ij}=d_j a_{ij}^*$,
where $D=\diag(d_1,\ldots,d_n)$. Taking imaginary parts yields
$(d_i+d_j)\operatorname{Im}a_{ij}=0$. Every entry is real,
so $A\in\RSym$. Conversely any real symmetric matrix admits
$D=I$ and belongs to $\CSym$.
\end{proof}

\subsubsection{Testing and constructing a positive diagonal metric}
The support graph here uses the entries of $A$ in the given coordinates.
In particular, changing to an eigenbasis before forming the graph
would change the question.

The complex cycle criterion is the equivalence of (1) and (2) in \cite[Corollary~4.20]{EngelSchneider}, credited there to Nowosad's Theorem~1. The real construction in \cite[Proposition~4.15]{McKeeSmyth} also works componentwise.
\begin{theorem}[Positive ratios and cycle products]\label{thm:QD-cycles}
Write $A=(a_{ij})$. Then $A\in\QD$ if and only if all three conditions hold.
\begin{enumerate}[label=(\roman*)]
\item Every $a_{ii}$ is real. For $i\ne j$, $a_{ij}=0$ exactly when $a_{ji}=0$.
\item Join $i$ and $j$ if the two off-diagonal entries are nonzero.
For every oriented edge the ratio
\begin{equation}
 r_{ij}=\frac{a_{ij}}{a_{ji}^*}
       =\frac{a_{ij}a_{ji}}{|a_{ji}|^2}
 \quad\text{is real and strictly positive}.
 \label{eq:QD-ratios}
\end{equation}
\item For each cycle $i_0,i_1,\ldots,i_k=i_0$,
\begin{equation}
 \prod_{\ell=0}^{k-1} r_{i_\ell i_{\ell+1}}=1 .
 \label{eq:QD-cycles}
\end{equation}
It suffices to check the fundamental cycles of any spanning forest.
\end{enumerate}
\end{theorem}
\begin{proof}
With $D=\diag(d_1,\ldots,d_n)>0$, the equation $A^\dagger D=DA$ is
\[
 d_i a_{ij}=d_j a_{ji}^* .
\]
This gives (i) and $r_{ij}=d_j/d_i$ on each edge, so the cycle
products telescope. Conversely (ii) implies $r_{ji}=1/r_{ij}$.
Choose a root in each component and give it weight one. Along each
tree edge from parent $i$ to child $j$ set $d_j=d_i r_{ij}$.
All assigned weights are positive. Each remaining edge closes one
cycle with the tree path between its endpoints. Its cycle condition
says exactly that $d_j=d_i r_{ij}$ holds on this edge too. Thus the
constructed $D$ works, including on isolated vertices. Two solutions
have constant weight ratio on each component, so one independent
positive scale per component describes all solutions.
\end{proof}

\begin{example}[Recovering the metric from a triangle]
Take
\begin{equation}
 T=\begin{pmatrix}
 0&2\mathrm i&3\mathrm i\\
 -\mathrm i&1&3\mathrm i\\
 -\mathrm i&-2\mathrm i&2
 \end{pmatrix},\qquad D=\diag(1,2,3).
 \label{eq:hierarchy-diagonal-triangle}
\end{equation}
Here $r_{12}=2$, $r_{23}=3/2$ and $r_{13}=3$. Starting with
$d_1=1$, the edges $12,23$ give $d_2=2$ and $d_3=3$.
The remaining edge $13$ gives the same value. Direct multiplication
confirms $T^\dagger D=DT$.
\end{example}

\begin{example}[Why the edge signs alone do not suffice]
Two paths to vertex three can prescribe different weights. Take
\[
 C=\begin{pmatrix}0&1&2\\1&0&1\\1&1&0\end{pmatrix}.
\]
All edge ratios are positive, yet $r_{12}r_{23}r_{31}=1/2$.
Thus $C\notin\QD$, even though
$\chi_C(t)=(t+1)(t^2-t-3)$ has distinct real roots and $C\in\QQ$.
\end{example}

\paragraph{Traces in fixed coordinates.}
Let $P_i=e_i e_i^\dagger$. Then
\[
 \tr(P_i A)=a_{ii},\qquad
 \tr(P_i A P_j A^\dagger)=|a_{ij}|^2,\qquad
 \tr(P_{i_1}A\cdots P_{i_k}A)=a_{i_1i_2}\cdots a_{i_ki_1}.
\]
The last identity with $k=2$ checks the sign in condition (ii) of
\cref{thm:QD-cycles}. Condition (iii) equates a cycle trace to
the conjugate of the reverse cycle trace.
The fixed projectors supply coordinate information. All traces of
words in $A,A^\dagger$ alone are unitarily invariant. The matrix
$C$ above lies in $\QQ\setminus\QD$, yet by
\eqref{eq:diagonal-metric-orbits} it is unitarily similar to a
member of $\QD$. The two-dimensional separation in
\cref{prop:metric-refinements} gives the same obstruction for
every $n\geq2$.

\paragraph{The Hatano--Nelson chain and ring.}\label{phys:chain}
The cycle condition detects the effect of a single boundary bond.
Take a clean asymmetric hopping model \cite{HatanoNelson} with
$n\ge3$, $t>0$ and real $g\ne0$. On the open chain the only
nonzero entries are
\[
 A_{j,j+1}=t \mathrm{e}^g,\qquad A_{j+1,j}=t \mathrm{e}^{-g},\qquad 1\le j<n .
\]
The equation $A^\dagger D=DA$ for $D=\diag(d_1,\ldots,d_n)>0$
reduces to $d_{j+1}/d_j=\mathrm{e}^{2g}$. Taking $d_1=1$ yields
$d_j=\mathrm{e}^{2g(j-1)}$. Both off-diagonals of $D^{1/2}AD^{-1/2}$
are $t$, so $A\in\QD$ \cite[Secs.~2--3]{FernandezChain}.
For the transformed vector $y$, the recurrence
$t(y_{j-1}+y_{j+1})=\lambda y_j$ has boundary values $y_0=y_{n+1}=0$.
Taking $y_j=\sin(k_rj)$ and pulling back by $D^{-1/2}$ gives
\[
 k_r=\frac{\pi r}{n+1},\qquad
 \lambda_r=2t\cos k_r,\qquad
 x^{(r)}_j=\mathrm{e}^{-g(j-1)}\sin(k_rj),\qquad 1\le r\le n .
\]
The right eigenvectors carry an exponential envelope toward the left
end for $g>0$ and toward the right end for $g<0$.

Close the ring by adding $A_{n1}=t\mathrm{e}^g$ and $A_{1n}=t\mathrm{e}^{-g}$.
The product of ratios around the loop is $\mathrm{e}^{2ng}\ne1$, excluding
$\QD$. To test spectral reality separately, insert $x_j=\mathrm{e}^{\mathrm i k j}$
with $k=2\pi r/n$ into the periodic equation. This gives
\[
 \lambda(k)=t(\mathrm{e}^{g+\mathrm i k}+\mathrm{e}^{-g-\mathrm i k})
 =2t(\cosh g\cos k+\mathrm i\sinh g\sin k).
\]
The values at $k=\pm2\pi/n$ form a nonreal pair, excluding $\RR$.

Both matrices are real, so $\mathcal P=I$ gives $\PTO$.
Reflection $R e_j=e_{n+1-j}$ reverses each directed bond, hence
$AR=RA^{\mathsf T}=RA^\dagger$ in both geometries. This symmetric
orthogonal witness gives $\JS$, $\VS$ and $\VO$. It fails as a
parity for $g\ne0$ because $RAR=A^{\mathsf T}\ne A$.
Thus the codes are $\wcode{433B|B}$ on the open chain and
$\wcode{033B|B}$ on the ring. At $g=0$ both return to $\RSym$.

\paragraph{Position relative to the four branches.}
The triangle $T$ in \eqref{eq:hierarchy-diagonal-triangle}
also shows that diagonal positivity alone implies none of the
four branch conditions. A real conjugation
witness must commute with $\diag(0,1,2)$, hence be diagonal. Its
diagonal entries must sum to zero on every pair of indices by
anticommutation with the imaginary part, so all vanish. Furthermore
\[
 \tr(T^2T^\dagger)=99+2\mathrm i,\qquad
 \tr([T,T^\dagger]^3)=396 .
\]
The first trace is unchanged by unitary similarity and conjugated by
either entrywise conjugation or taking the adjoint, using cyclicity.
The second changes sign under transposition, since
$[T^{\mathsf T},T^*]=-[T,T^\dagger]^{\mathsf T}$.
Thus $T\in\QD\setminus(\EE\cup\mathcal J\cup\UA\cup\VT)$.
The real rotation $J_0=\left(\begin{smallmatrix}0&1\\-1&0\end{smallmatrix}\right)$
gives the reverse separations. It is real, the reflection
$\diag(1,-1)$ intertwines it with its transpose and adjoint, and its
spectrum is nonreal. Both examples extend by disjoint real scalar blocks.

\subsection{Hermitian and real-symmetric subclasses}
\label{sec:Hermitian-real-symmetric}
Specializing the diagonal metric in $\QD$ to $D=I$ gives
\begin{equation}
 \HH=\{A:A^\dagger=A\}
 =\RR\cap\{A:AA^\dagger=A^\dagger A\}.
 \label{eq:Hermitian-normal-real}
\end{equation}
A normal matrix is unitarily diagonalizable. Its eigenvalues are
all real exactly when it is Hermitian. Thus a nonnormal matrix in $\QQ$ cannot be made
Hermitian by a unitary change of coordinates, even though a nonunitary
similarity and a positive metric are available.

At the real-symmetric endpoint we also require real entries in
the given basis. Thus
\begin{equation}
 \RSym=\{A:A=A^{\mathsf{T}}=A^{*}\}=\HH\cap\CSym.
\end{equation}
It has $n(n+1)/2$ real parameters. The real spectral theorem gives
$A=ODO^{\mathsf{T}}$, with $O$ real orthogonal and $D$ real diagonal. For every
signature $p+q=n$,
\begin{equation}
 \mathcal P=O\diag(I_p,-I_q)O^{\mathsf{T}}
\end{equation}
is a real orthogonal involution commuting with $A$. With $\mathcal T=K$
this proves $\RSym\subseteq\PTO$ and unbroken PT symmetry, including
semisimple repeated eigenvalues.

Every two-dimensional Hermitian matrix lies in $\PTO$ by
\cref{lem:two-nesting-inclusions}. For $n\geq3$ the example
in \cref{ex:hermitian-triangle} lies outside $\PP$. The identity
$\HH\cap\PP=\HH\cap\PTO$ holds in all dimensions by polar
normalization (\cref{lem:polar-parity} and
\eqref{eq:symmetric-PT-orthogonal}). It explains the change in
the Hermitian regions of
\cref{fig:Euler-spectral-PT,fig:Euler-two-spectral-PT}.
For a chosen orthogonal parity, real orthogonal diagonalization of that
parity puts its Hermitian PT matrices into the form
\begin{equation}
 \begin{pmatrix}B&\mathrm{i}C\\-\mathrm{i}C^{\mathsf{T}}&D\end{pmatrix},
 \qquad B=B^{\mathsf{T}},\quad D=D^{\mathsf{T}},\quad B,C,D\ \hbox{real}.
 \label{eq:Hermitian-orthogonal-PT-block}
\end{equation}
Real-symmetric matrices are obtained in this same parity basis by $C=0$.
The zero cross block expresses the simultaneous requirements of
real symmetry and commutation with this particular parity.
The endpoint identities for the three branches below $\GG$ are established
in \cref{sec:all-intersections}. The transpose branch is treated in
\cref{sec:complex-symmetric}.

\subsection{Strict inclusions and separating witnesses}
\label{sec:metric-refinements}
The first two steps inside $\RR$ restrict the Jordan form.
The remaining steps depend on the given coordinates. The
conditions on the form and the matrix are
\begin{equation}
 \begin{array}{c|l}
 \text{Class}&\text{Condition on the form or the matrix}\\ \hline
 \RR & \spec A\subseteq\R\\
 \Nzero & \eta=\eta^\dagger\text{ invertible},\quad \eta A\succeq0\\
 \QQ & \eta>0,\quad A^\dagger\eta=\eta A\\
 \QD & \eta=D>0\text{ diagonal},\quad A^\dagger D=DA\\
 \HH & \eta=I,\quad A^\dagger=A\\
 \RSym & A^\dagger=A,\quad A^*=A
 \end{array}
 \label{eq:metric-refinements}
\end{equation}
Each row with a free form allows its own choice. For example,
$A=\diag(1,-1)$ belongs to $\Nzero$ with $\eta=A$ and to
$\QQ$ with $\eta=I$. No positive metric makes $\eta A\succeq0$
for this $A$, since $e_2^\dagger\eta A e_2=-e_2^\dagger\eta e_2<0$.

\begin{proposition}[The main sequence within the real spectrum]
\label{prop:metric-refinements}
For $n\geq2$,
\begin{equation}
 \boxed{\RR\supsetneq\Nzero\supsetneq\QQ\supsetneq\QD
        \supsetneq\HH\supsetneq\RSym.}
 \label{eq:metric-refinement-chain}
\end{equation}
At $n=1$ all six classes consist of the real scalars.
\end{proposition}
\begin{proof}
\Cref{prop:Nzero-jordan} gives $\Nzero\subseteq\RR$.
Since $R_A=0$ implies $AR_A=0$, \eqref{eq:successive-residual-tests}
gives $\QQ\subseteq\Nzero$. Restricting the positive metric to a
positive diagonal matrix and then to $I$ gives the next two.
Requiring real entries gives the last. For a scalar each
condition is equivalent to reality.

For strictness, each of the first five rows below belongs to
the indicated class and fails the next test. The last row
shows the endpoint. We give the exact codes at size two in
the notation of \cref{sec:five-code-selections}. Here $N_2=E_{12}$.
\begin{center}\small
\setlength{\tabcolsep}{4pt}\renewcommand{\arraystretch}{1.55}
\begin{tabularx}{\linewidth}{@{}cclX@{}}
\toprule
Class & Matrix & Exact code & Decisive property\\\midrule
$\RR$ & $I_2+N_2$ & $\wcode{133B|B}$ &
The size-two block is at $1$.\\
$\Nzero$ & $N_2$ & $\wcode{233B|B}$ &
The block at zero is defective.\\
$\QQ$ & $\begin{psmallmatrix}0&1\\0&1\end{psmallmatrix}$ & $\wcode{333B|B}$ &
The eigenvalues are $0,1$. The unpaired upper entry excludes $\QD$.\\
$\QD$ & $\begin{psmallmatrix}0&2\\1&0\end{psmallmatrix}$ & $\wcode{433B|B}$ &
$D=\diag(1,2)$ works, whereas $I$ fails.\\
$\HH$ & $\begin{psmallmatrix}1&\mathrm i\\-\mathrm i&2\end{psmallmatrix}$ & $\wcode{533B|B}$ &
The off-diagonal entries are nonreal.\\
$\RSym$ & $\diag(1,2)$ & $\wcode{633B|3}$ &
The matrix is real and symmetric.\\
\bottomrule
\end{tabularx}
\end{center}
For the remaining coordinates, observe that the first four
matrices are real and admit parity $I$. Put $F=\left(\begin{smallmatrix}0&1\\1&0\end{smallmatrix}\right)$
and $Z=\diag(1,-1)$. The symmetric orthogonal coefficients
$F,F,(F-Z)/\sqrt2,F$, respectively, intertwine these matrices
with their transposes and hence with their adjoints. The fifth
matrix admits $Z$ for parity and transposition, and $I$ for the
adjoint. In the last row $I$ implements all three symmetries.
Only this matrix equals its own transpose.

Adjoin $0_{n-2}$ to each matrix. The new scalar blocks leave
the nontrivial Jordan blocks unchanged. A diagonal metric
restricts to the original principal block and extends by an
identity block. Hermiticity and reality are also preserved
and reflected by this extension. All five separations therefore
persist for every $n\geq2$.
\end{proof}

This completes the main sequence. We now return to $\GG$ to
study the first branch of \cref{fig:hierarchy}.

\section{Real-conjugate-symmetric matrices and their PT subclasses}
\label{sec:real-parity}
\label{sec:real-conjugation-branch}
The first branch below $\GG$ restricts the coefficient of a
commuting antilinear symmetry to be real,
$AS=SA^*$, with $S$ real invertible. This is a condition in the
fixed coordinate real structure. Following the hierarchy, we begin
with real invertibility, then add involutivity, and finally
orthogonality:
$\GG\supseteq\EE\supseteq\PP\supseteq\PTO$.
The first restriction gives $\EE$; $S^2=I$ selects the PT class,
and real orthogonality selects $\PTO$. Spectral reality and a
complete eigenbasis remain additional conditions. The order below
keeps these witness constraints separate before discussing their
intersections, coordinate dependence, and trace certificates.
The comparison of $\EE$ with the main sequence and the adjoint branch,
including its six- and eight-level thresholds, needs witnesses from
the later branches and is therefore made in \cref{sec:ER-intersections};
the regions it shares with the main sequence and the adjoint branch follow in \cref{sec:ER-shared-regions}.

\subsection{Real invertible intertwiners: exact membership}
\label{sec:real-invertible}
We derive the linear test and witness normalization in fixed
coordinates. The negative-square Jordan pairing goes back to
\cite[Theorem~4]{Scolarici}.
The real-conjugate-symmetric class
\begin{equation}
 \boxed{\EE:=\{A=X+\mathrm{i}Y:\exists S\in\GL(n,\R),
       \ [S,X]=0,\ \{S,Y\}=0\}}
 \label{eq:ER-definition}
\end{equation}
requires an invertible real conjugation intertwiner, but does not require
$S^2=I$. Equivalently, $A$ commutes with $\Theta=SK$ for real
invertible $S$. Its position is
\begin{equation}
 \PTO\subsetneq\PP\subsetneq\EE\subsetneq\GG
 \qquad(n\geq2).
 \label{eq:ER-chain}
\end{equation}
The matrix $\wmat{013B|B}$ in \eqref{eq:JO-included-nonreal} witnesses
$\EE\setminus\PP$: its real intertwiners are $bJ_0$, with
$J_0^2=-I$. Strictness of $\PTO\subsetneq\PP$ is witnessed by the
oblique two-level matrix $\wmat{321S|S}$ in \eqref{eq:UA-oblique-two}.
For $\EE\subsetneq\GG$ use $\wmat{201S|B}=(1+\mathrm{i})N_2$.
Its entrywise parts both equal $N_2$, so a real intertwiner must
commute and anticommute with $N_2$, forcing $SN_2=0$ and excluding
invertibility. Yet $\wmat{201S|B}\in\RR\subseteq\GG$. Disjoint real scalar
extensions preserve these obstructions for larger $n$.
In dimension one these classes reduce to real scalars.

For the strict orthogonal-parity refinement, take
\begin{equation}
 \wmat{321S|S}=\begin{pmatrix}0&1+\mathrm i\\0&1\end{pmatrix},\quad
 \mathcal P_2=\begin{pmatrix}1&-2\\0&-1\end{pmatrix}.
 \label{eq:UA-oblique-two}
\end{equation}
Here $\mathcal P_2^2=I$, $\wmat{321S|S}\mathcal P_2=\mathcal P_2(\wmat{321S|S})^*$. Its eigenvalues $0,1$ are simple real.
There is no orthogonal real parity: any nonscalar symmetric
involution commuting with the real part $X$ would orthogonally
diagonalize that nonsymmetric $X$, an impossibility; the scalar
choices $\pm I$ fail on its nonzero imaginary part. Thus
$\wmat{321S|S}\in\PP\setminus\PTO$.
\paragraph{An exact linear certificate.}
Compute a real basis $S_1,\ldots,S_k$ for the linear equations
$SX=XS$, $SY=-YS$. Then
\begin{equation}
 \boxed{A\in\EE\iff
 \det\Bigl(\sum_{j=1}^k t_jS_j\Bigr)
       \text{ is not identically zero on }\R^k.}
 \label{eq:ER-determinant-test}
\end{equation}
A nonzero real polynomial cannot vanish on all real arguments.
For use in the intersection dictionary, write this condition as
$\mathsf E(A)$; an equivalent polynomial-feasibility formulation
adjoins real unknowns $S,u$ and the equation $u\det S=1$ to the
two linear intertwining equations. This test imposes no involution
or orthogonality condition. Real similarity preserves $\EE$,
whereas arbitrary complex similarity need not preserve the reality
of its witness.

\subsection{Real decomposition and block form}
\label{sec:ER-normalization}
\begin{theorem}[Real decomposition and block form for real invertible symmetry]
\label{prop:ER-normal-form}
\label{thm:ER-real-form}
For $A=X+\mathrm{i}Y\in M_n(\C)$ with $X,Y$ real, the following
conditions are equivalent:
\begin{enumerate}[label=(\roman*)]
\item $A\in\EE$.
\item There is a real $S_0$ such that
\begin{equation}
 S_0^4=I,\qquad [X,S_0]=0,\qquad\{Y,S_0\}=0.
 \label{eq:ER-fourth-order-test}
\end{equation}
\item There is a real direct-sum decomposition
\begin{equation}
 \R^n=V_+\oplus V_-\oplus W,
 \label{eq:ER-real-decomposition}
\end{equation}
where $X$ preserves all three summands,
$YV_+\subseteq V_-$, $YV_-\subseteq V_+$, $YW\subseteq W$,
and $W$ carries a real complex structure $J$ with
\begin{equation}
 J^2=-I_W,\qquad [X|_W,J]=0,\qquad\{Y|_W,J\}=0.
 \label{eq:ER-negative-grading}
\end{equation}
\item There are nonnegative integers $p,q,m$ with $p+q+2m=n$ and
a real invertible matrix $R$ such that
\begin{equation}
 \boxed{
 R^{-1}AR=
 \begin{pmatrix}
 B&\mathrm{i}C&0&0\\
 \mathrm{i}D&E&0&0\\
 0&0&U&V\\
 0&0&-V^*&U^*
 \end{pmatrix}.}
 \label{eq:ER-explicit-block-form}
\end{equation}
Here $B\in M_p(\R)$, $E\in M_q(\R)$,
$C\in M_{p,q}(\R)$, $D\in M_{q,p}(\R)$,
and $U,V\in M_m(\C)$. Zero-sized blocks are omitted.
\end{enumerate}
No orthogonality of the real decomposition or of $R$ is assumed.
\end{theorem}
\begin{proof}
For (i)$\Rightarrow$(ii), start with a real invertible witness $S$.
Put $C_0=S^2$, which commutes with $X,Y,S$. The real primary
decomposition of $C_0$ separates its negative-real eigenvalues from
all other eigenvalues. Its projections are real polynomials in $C_0$.
Let $B_0$ be the direct sum of the principal square root of
$-C_0$ on the negative-real summand and the principal square root
of $C_0$ on the complementary summand. Interpolation on the two
spectral sets, including the required Jordan derivatives, gives
$B_0$ as a real polynomial in $C_0$. Thus $B_0$ commutes with
$X,Y,S$. The normalized witness $S_0=SB_0^{-1}$ retains both
intertwining equations. Its square $C_0B_0^{-2}$ is $-I$ on the
negative-real summand and $I$ on its complement. Hence $S_0^4=I$
and $S=S_0B_0$.

For (ii)$\Rightarrow$(iii), the polynomial $t^4-1$ has simple roots.
Take $V_\pm=\ker(S_0\mp I)$ and $W=\ker(S_0^2+I)$ over $\R$.
They form a direct sum. Commutation with $X$ preserves these spaces;
anticommutation with $Y$ exchanges $V_+,V_-$ and preserves $W$.
On $W$ put $J=S_0|_W$, giving \eqref{eq:ER-negative-grading}.
Since $J^2=-I_W$, the dimension of $W$ is even, say $2m$.

For (iii)$\Rightarrow$(iv), choose real bases of $V_+,V_-$ and
a real basis of $W$ in which
\[
 J=\mathfrak J_m:=\begin{pmatrix}0&I_m\\-I_m&0\end{pmatrix}.
\]
The stated preservation and exchange properties give the positive
block $\left(\begin{smallmatrix}B&\mathrm{i}C\\\mathrm{i}D&E\end{smallmatrix}\right)$
and eliminate its couplings with $W$. For the remaining complex
block $Q$, \eqref{eq:ER-negative-grading} says
$Q\mathfrak J_m=\mathfrak J_mQ^*$. Writing $Q$ in four
$m\times m$ blocks and equating entries gives precisely
\[
 Q=\begin{pmatrix}U&V\\-V^*&U^*\end{pmatrix}.
\]

Finally, for a matrix in (iv), the real matrix
$\widehat S_0=\diag(I_p,-I_q,\mathfrak J_m)$ is invertible,
has fourth power $I$, and satisfies
$(R^{-1}AR)\widehat S_0=\widehat S_0(R^{-1}AR)^*$.
Because $R$ is real, $S_0=R\widehat S_0R^{-1}$ is a real
invertible witness for $A$. This proves (iv)$\Rightarrow$(i).
\end{proof}
Permuting the coordinates inside $W$ gives the equivalent interleaved
notation used for the witness types and dimension counts:
\begin{equation}
 S_0=\diag(I_p,-I_q,J_m),\qquad A=A_+\oplus A_-,\qquad
 J_m=I_m\otimes J_0,
 \label{eq:ER-normal-form}
\end{equation}
in adapted real coordinates, with $A_-J_m=J_mA_-^*$.
The block $Q$ in \eqref{eq:ER-explicit-block-form} is the complex
representation of an $m\times m$ quaternionic matrix; its two
arbitrary complex blocks make its $4m^2$ real parameters explicit.

This is the analogue of \cref{thm:real-grading}: $A\in\PP$ exactly
when a representation in \eqref{eq:ER-explicit-block-form} can be
chosen with $m=0$. For $\PTO$, one can in addition choose $R$
real orthogonal. A representation with $m>0$ does not itself exclude
another representation with $m=0$; for example $I_2$ admits both.
The decomposition and its sizes therefore describe possible witnesses,
not unique invariants of $A$ under real similarity.

This normalization is a membership construction. When a particular
$S$ is prescribed, replacing it by the normalized witness can enlarge
the permitted perturbation space. Retaining the additional commutation
relation with $S^2$ preserves the original constraint.

\paragraph{Negative-square symmetry and the fixed real structure.}
The normalized negative-square block in \eqref{eq:ER-normal-form}
satisfies an antilinear symmetry relation with square $-I$. The general
Jordan criterion below concerns an arbitrary complex coefficient; the
real-coordinate requirement of $\EE$ remains an additional condition.

We give the finite-dimensional pairing criterion of
\cite[Theorem~4]{Scolarici} and identify the extra requirement in
the chosen coordinates.
\begin{proposition}[Negative-square symmetry and the fixed-basis qualification]
\label{prop:negative-square-converse}
A complex matrix admits an invertible antilinear map $\Theta$ with
$A\Theta=\Theta A$ and $\Theta^2=-I$ if and only if its nonreal
conjugate eigenvalues have matching Jordan partitions and, at every
real eigenvalue, the number of Jordan blocks of each size is even.
This is a criterion for a possibly complex coefficient in $\Theta=SK$.
It does not guarantee a real $S$ in the prescribed coordinates.
\end{proposition}
\begin{proof}
The map $\Theta$ carries the primary space at $\lambda$ to that at
$\lambda^*$ and preserves chain lengths. At a real eigenvalue $\lambda$,
put $V_k=\ker(A-\lambda I)^k$ and $d_k=\dim_{\C} V_k$, with $d_0=0$.
Since $\lambda$ is real, $(A-\lambda I)^k$ commutes with $\Theta$,
so $\Theta$ preserves each $V_k$. In any basis of $V_k$ its action
on coordinates has the form $z\mapsto C_k z^*$. Squaring gives
\[
 C_k C_k^*=-I_{d_k},\qquad
 0<|\det C_k|^2=(-1)^{d_k}.
\]
Hence every $d_k$ is even. Equivalently, the antilinear map with
square $-I$ makes $V_k$ a quaternionic vector space.

A Jordan chain of length $\ell$ at $\lambda$ contributes $\min(k,\ell)$
to $d_k$. Thus $d_k-d_{k-1}$ counts the chains of length at least $k$.
Subtracting the count for $k+1$ gives the number of blocks of size
exactly $k$,
\[
 (d_k-d_{k-1})-(d_{k+1}-d_k)=2d_k-d_{k-1}-d_{k+1},
\]
which is even. This argument pairs chains even when the eigenvectors
alone do not span the primary space.

Conversely, pair
equal-length chains, either at the same real eigenvalue or at
$\lambda,\lambda^*$, and define the antilinear signed exchange
$e_j\mapsto f_j$, $f_j\mapsto-e_j$. It commutes with the Jordan matrix
and has square $-I$.

If $W$ is the change from that chain basis to the original basis and
$J$ is the real signed-exchange matrix, the resulting coefficient is
\begin{equation}
 S=WJ(W^*)^{-1},\qquad SS^*=-I.
 \label{eq:negative-square-coordinate-change}
\end{equation}
There is no reason for this $S$ to be real. In particular the conclusion
is $SS^*=-I$, not $S^2=-I$ in arbitrary original coordinates.
\end{proof}

This qualification is substantive. Put
\begin{equation}
 B=\begin{pmatrix}1&\mathrm i&\mathrm i\\
 -\mathrm i&2&\mathrm i\\-\mathrm i&-\mathrm i&3\end{pmatrix},
 \qquad A=B\oplus B.
 \label{eq:negative-square-not-real-witness}
\end{equation}
Here $B$ is the Hermitian triangle of \cref{ex:hermitian-triangle},
with distinct eigenvalues $0,2,4$. Thus $A$ satisfies the Jordan
criterion, with each eigenvalue occurring twice. Nevertheless $A\notin\EE$.
Indeed every $3\times3$ block $T$ of a real conjugation intertwiner
would commute with $\diag(1,2,3)$, so would be diagonal. Anticommutation
with $\operatorname{Im}B$ then gives $t_i+t_j=0$ for all three pairs,
forcing $T=0$. Every block vanishes. The abstract negative-square
criterion must therefore not be used as a fixed-basis membership test
for $\EE$; that test remains \eqref{eq:ER-determinant-test}.

For $A\in\EE$ with real spectrum, the normalization in
\cref{prop:ER-normal-form} already supplies a parity on the block
where the normalized solution squares to $I$. If the remaining block
has dimension two or four, \cref{lem:ER-negative-four-parity} constructs
a parity there as well. Their direct sum then gives a parity for $A$.
In general the decomposition depends on the chosen solution. To rule
out a real parity one must exclude all real involutions in the solution
space, including those that could mix the blocks.

\subsection{The involutory subclass: real grading and block form}
\label{sec:PT-involutory}
Within $\EE$, impose the additional requirement $S^2=I$.
For $A=X+\mathrm{i}Y$ with $X,Y$ real, a real $S$ satisfies $AS=SA^{*}$ exactly
when $SX=XS$ and $SY=-YS$. Thus
\begin{equation}
 \boxed{A\in\PP\iff\exists S\in M_n(\R):
 [S,X]=0,\ \{S,Y\}=0,\ S^2=I.}\label{eq:real-parity-system}
\end{equation}
Unlike the general complex-$S$ problem, existence of a real invertible
solution of the two linear equations does not by itself guarantee a real
involutory solution.

For the fixed-involution formulation see
\cite[Theorem~6.1]{TrenchConjugate} and for the signature
description see \cite{Deng}.
\begin{theorem}[Real grading and block form]\label{thm:real-grading}
The following are equivalent:
\begin{enumerate}[label=(\roman*)]
\item $A\in\PP$;
\item there is a real direct-sum decomposition $\R^n=V_+\oplus V_-$ such
that $X$ preserves each summand and $Y$ exchanges them;
\item for some real invertible $R$ and $p+q=n$,
\begin{equation}
 R^{-1}AR=\begin{pmatrix}B&\mathrm{i}C\\\mathrm{i}D&E\end{pmatrix},
 \quad B,E,C,D\text{ real},\label{eq:parity-block}
\end{equation}
where $B,E$ have sizes $p,q$, and $C,D$ sizes $p\times q,q\times p$.
\end{enumerate}
\end{theorem}
\begin{proof}
The polynomial $t^2-1$ has simple roots, so a real involution is
diagonalizable over $\R$ with eigenspaces $V_\pm$. The commutator condition
makes $X$ preserve them and the anticommutator makes $Y$ exchange them.
Conversely define $S$ to be $+I$ and $-I$ on the two real summands.
Choosing bases in those spaces gives \eqref{eq:parity-block}, and in that
basis $S_0=\diag(I_p,-I_q)$. Direct multiplication gives all assertions.
\end{proof}
In the parity basis of \eqref{eq:parity-block}, the phase matrix
$F=\diag(I_p,\mathrm{i}I_q)$ gives
\begin{equation}
 F^{-1}\begin{pmatrix}B&\mathrm{i}C\\\mathrm{i}D&E\end{pmatrix}F
 =\begin{pmatrix}B&-C\\D&E\end{pmatrix}.
 \label{eq:PT-phase-realification}
\end{equation}
Thus the similarity $RF$ sends $A$ to a real matrix. For a general
real involution, $R$ need not be orthogonal, so this similarity need
not be unitary. The orthogonal subclass below provides unitary
realification. Realification alone allows both real eigenvalues and
nonreal conjugate pairs.

For a specified real involution, the block form and phase realification
are the equal-involution specialization of \cite[Theorem~6.1]{TrenchConjugate};
this is also the signature parametrization used in \cite[Sec.~II]{Deng}.
Nonsymmetric $S$ is allowed: the matrix $R$ is not required to be orthogonal.

\begin{remark}[Real $S$ need not be symmetric]
For example
$S=\left(\begin{smallmatrix}1&a&0\\0&-1&0\\0&0&1\end{smallmatrix}\right)$
with $a\ne0$ is a real nonsymmetric involution with repeated eigenvalue
$+1$. Repeated eigenvalues are compatible with diagonalizability: $S^2=I$
excludes nontrivial Jordan blocks of $S$. Distinctness of
$X$ in the graph criteria below is a completely different condition.
\end{remark}

\subsection{The orthogonal subclass and unitary realification}
\label{sec:PT-orthogonal}
The final restriction retains $S^2=I$ and also requires real orthogonality.
Thus for $\PTO$ the real grading in \cref{thm:real-grading} must be orthogonal.
Equivalently, there are $O\in O(n,\R)$ and $p+q=n$ such that
\begin{equation}
 \begin{gathered}
 O^{\mathsf{T}}AO=\begin{pmatrix}B&\mathrm{i}C\\
                       \mathrm{i}D&E\end{pmatrix},\qquad B,C,D,E\ \hbox{real},\\
 \mathcal P=O\diag(I_p,-I_q)O^{\mathsf{T}}.
 \end{gathered}
 \label{eq:PT-orthogonal-block}
\end{equation}
The square blocks $B,E$ need not be symmetric, and the rectangular
blocks $C,D$ are independent. Put
\begin{equation}
 V=O\diag(I_p,\mathrm{i}I_q).
\end{equation}
Then $V$ is unitary, $\mathcal P K=VKV^{-1}$, and
\begin{equation}
 V^\dagger AV=\begin{pmatrix}B&-C\\D&E\end{pmatrix}\in M_n(\R).
 \label{eq:PT-orthogonal-realification}
\end{equation}
Thus the fixed-parity family is isometric to $M_n(\R)$ in both the
spectral and Frobenius norms. For a nonsymmetric real parity the
corresponding similarity need not preserve either norm. In both
cases the real representative may have nonreal conjugate pairs.

An input-level certificate uses a real orthogonal projector:
\begin{equation}
 \boxed{A\in\PTO\iff\exists E=E^{\mathsf{T}}\in M_n(\R):
 E^2=E,\quad[X,E]=0,\quad Y=EY+YE.}
 \label{eq:PT-orthogonal-projector}
\end{equation}
Indeed $\mathcal P=I-2E$ converts these equations to the parity
commutator, anticommutator and involution equations. Removing $E=E^{\mathsf{T}}$
gives $\PP$, rather than $\PTO$.

\subsection{Changes of basis and real witnesses}
Under $A'=R^{-1}AR$, an antilinear symmetry transforms as
\begin{equation}
 S'=R^{-1}SR^{*},\qquad \Theta'=S'K.
\end{equation}
For real $R$ this becomes ordinary real similarity of $S$. For complex $R$
it need not preserve the reality of $S$. Consequently a real Jordan form
of $A$ proves existence of a \emph{generalized} symmetry, but does not
decide membership in $\PP$ or $\EE$ in the original real structure.

\begin{example}[Even Hermitian matrices can fail real parity]\label{ex:hermitian-triangle}
Return to the \hyperref[phys:triangle]{magnetic triangle} of
\cref{sec:opening-examples}. In the witness notation it is
\begin{equation}
 \wmat{503S|S}=A=\begin{pmatrix}1&\mathrm{i}&\mathrm{i}\\-\mathrm{i}&2&\mathrm{i}\\-\mathrm{i}&-\mathrm{i}&3\end{pmatrix}.
 \label{eq:intersections-H-triangle}
\end{equation}
This is Hermitian, hence in $\HH\subseteq\QQ\subseteq\RR\subseteq\GG$.
Its real part $X=\diag(1,2,3)$ has distinct eigenvalues, so any real matrix
commuting with $X$ is diagonal, say $S=\diag(s_1,s_2,s_3)$.
The imaginary part has every off-diagonal entry nonzero. Anticommutation
forces $s_1+s_2=s_1+s_3=s_2+s_3=0$, hence $S=0$.
There is no real invertible intertwiner, let alone a real involution.
Thus $\wmat{503S|S}\notin\EE$, and therefore $\wmat{503S|S}\notin\PP$.
This proves $\HH\nsubseteq\EE$ in dimension three as well as its exclusion from PT.
\end{example}

\begin{example}[A matrix whose invertible real intertwiners all have negative scalar square]\label{ex:negative-square}
Let
\[
 A=C=J_0+\mathrm{i}D,\qquad
 J_0=\begin{pmatrix}0&1\\-1&0\end{pmatrix},\qquad D=\diag(1,-1).
\]
A real conjugation intertwiner must commute with $J_0$ and
anticommute with $D$. The first condition gives $S=aI+bJ_0$;
the second forces $a=0$. Thus the invertible solutions are exactly
$S=bJ_0$, $b\ne0$, with squares $-b^2I$. Hence
$A\in\EE\setminus\PP$. The same matrix will illustrate the
adjoint branch in \eqref{eq:JO-included-nonreal}.
The characteristic polynomial is $t^2+2$. Thus $A$ is diagonalizable
with a nonreal conjugate pair and belongs to $\GG$. The example
shows why \cref{lem:ER-negative-four-parity} requires real spectrum
even in dimension two. For an explicit commuting antilinear involution
$S_{\C}K$, put
\begin{equation}
 S_{\C}=\frac1{\sqrt2}\begin{pmatrix}\mathrm{i}&1\\1&\mathrm{i}\end{pmatrix}.
\end{equation}
It satisfies $S_{\C}S_{\C}^{*}=I$ and $AS_{\C}=S_{\C}A^{*}$.
This example also shows that equal dimensions of two families in dimension
two do not imply equality of their full sets under our definitions.
\end{example}

\begin{example}[A real-spectrum defective matrix outside $\EE$]\label{ex:defective-outside-real-witnesses}
Let $A=(1+\mathrm{i})N_2$. It has the real spectrum $\{0,0\}$, hence is in $\GG$.
But $X=Y=N_2\ne0$. A real $S$ commuting with $X$ and anticommuting with
$Y$ would satisfy $SN_2=0$. This is impossible for invertible $S$.
Thus $\RR\nsubseteq\EE$, and hence $\RR\nsubseteq\PP$, even in dimension two when defects are admitted.
\end{example}

\subsection{Two-dimensional membership and nesting inclusions}
At size two, spectral assumptions give additional whole-class inclusions
used in \cref{sec:full-code-small}. With coordinate conjugation fixed,
Eq.~(B2) of \cite{Deng} establishes
$\PP\subsetneq\mathcal J=\GG=\CC$. The argument following that equation
constructs a real parity for every $A\in\QQ$. Here we derive the full real-parity membership test
\eqref{eq:eight-two-P-test} and use it to prove the following inclusions.

\begin{lemma}[Two-dimensional spectral inclusions in the parity branch]
\label{lem:two-nesting-inclusions}
At size two, $\QQ\subseteq\PP$ and $\HH\subseteq\PTO$.
\end{lemma}
\begin{proof}
For a two-level matrix with $\chi_A\in\R[t]$, write
$A=aI+X_0+\mathrm{i}Y$, where $a=\tr A/2\in\R$ and $X_0,Y$
are real and traceless. Reality of the characteristic polynomial gives
$X_0Y+YX_0=0$. The real-parity test is
\begin{equation}
 \boxed{A\in\PP\iff
 X_0=0\quad\text{or}\quad Y=0\quad\text{or}\quad
 \gamma:=\tfrac12\tr X_0^2>0.}
 \label{eq:eight-two-P-test}
\end{equation}
Indeed, if both $X_0$ and $Y$ are nonzero, every real matrix commuting
with the nonscalar $X_0$ is $a_0I+b_0X_0$. Anticommutation with $Y$
forces $a_0=0$; its square is $b_0^2\gamma I$, so an involution exists
exactly when $\gamma>0$. If $Y=0$, use parity $I$. If $X_0=0$
and $Y\ne0$, choose a real vector $v$ such that $v,Yv$ are independent.
Such a vector exists because a nonzero traceless two-by-two matrix is
nonscalar. Since $Y^2=\tfrac12\tr(Y^2)I$, its matrix in the basis
$(v,Yv)$ is off diagonal. The involution $\diag(1,-1)$ in that basis
anticommutes with $Y$, giving a real parity in the original coordinates.

For a nonscalar quasi-Hermitian matrix,
$\delta=\tfrac12\tr(A-aI)^2>0$. If $X_0\ne0$ and $\gamma<0$, a
real basis puts $X_0$ into a nonzero multiple of $J_0$;
anticommutation then makes $Y$ real symmetric and traceless, so
$\tfrac12\tr Y^2\geq0$. If $\gamma=0$ and $X_0\ne0$, put $X_0$
into nilpotent Jordan form; anticommutation gives
$Y=\left(\begin{smallmatrix}u&v\\0&-u\end{smallmatrix}\right)$,
again with $\tfrac12\tr Y^2\geq0$. Both cases contradict
$\delta=\gamma-\tfrac12\tr Y^2>0$. Hence the real-parity test holds.
Real scalar matrices use parity $I$, proving $\QQ\subseteq\PP$.

If $A$ is Hermitian, then $X_0^{\mathsf T}=X_0$ and
$Y^{\mathsf T}=-Y$. For $X_0\ne0$, $\gamma>0$ and
$\mathcal P=X_0/\sqrt\gamma$ is a real orthogonal involution commuting
with $X_0$ and anticommuting with $Y$. For $X_0=0$, take
$\mathcal P=\diag(1,-1)$, which anticommutes with every real
skew-symmetric two-by-two matrix. Thus $\HH\subseteq\PTO$.
\end{proof}

\subsection{Spectral tests and unbroken PT symmetry}
\label{sec:unbroken-PT}
The real-spectrum sector $\RR\cap\PP$ of PT symmetry can include
Jordan defects. Under the convention of
\cref{sec:PT-conventions}, its diagonalizable part is precisely
the unbroken PT class:
\begin{equation}
 \begin{gathered}
 \mathcal{PT}_{\mathrm{unbroken}}
 =\RR\cap\PP\cap\{\text{diagonalizable}\}=\QQ\cap\PP,
 \\
 \mathcal{PT}_{\mathrm O,\mathrm{unbroken}}=\QQ\cap\PTO.
 \end{gathered}
 \label{eq:unbroken-PT-class}
\end{equation}
The sector $\EE\cap\QQ$ is the quasi-Hermitian sector of $\EE$;
unbroken PT symmetry additionally requires membership in $\PP$.

\paragraph{Exact spectral and diagonalizability tests.}
At the level of tests, real parity already ensures a real characteristic
polynomial. Therefore
\begin{equation}
 \boxed{A\in\PP\ \Longrightarrow\
 A\in\RR\cap\PP\iff\MM(A)\succeq0.}\label{eq:intersection-trace}
\end{equation}
To additionally obtain a positive metric impose either $q_A(A)=0$ or
the Gram-rank condition of \cref{thm:rank-diag}.

\paragraph{An eigenbasis fixed pointwise by PT.}
For a specified commuting antilinear involution $\Theta=\mathcal{P}K$, unbroken
PT symmetry, as defined here, is equivalent to the existence of a complete
eigenbasis fixed by $\Theta$. To see this, a real-eigenvalue eigenspace
$E_\lambda$ is invariant under $\Theta$, and every $v\in E_\lambda$ has
the decomposition
\begin{equation}
 v=\frac{v+\Theta v}{2}
   +\mathrm{i}\,\frac{v-\Theta v}{2\mathrm{i}},
 \label{eq:PT-fixed-vector-decomposition}
\end{equation}
where both $(v+\Theta v)/2$ and $(v-\Theta v)/(2\mathrm{i})$ are fixed by $\Theta$.
Thus $E_\lambda$ is the complexification of its fixed real subspace,
and a real basis of that subspace is a complex basis of $E_\lambda$.
Diagonalizability makes the union of these bases complete.
Conversely, if $Av=\lambda v$ and $\Theta v=v\ne0$, commutation gives
$\lambda v=A\Theta v=\Theta Av=\lambda^{*} v$, so $\lambda$ is real.
A complete such eigenbasis therefore implies both spectral reality and
diagonalizability, proving \eqref{eq:unbroken-PT-class}.

This asserts the existence of a suitable invariant eigenbasis, including
at degeneracies; it does not assert that every vector in a degenerate
eigenspace is an antilinear eigenvector. A real-spectrum defective
exceptional point is outside the unbroken class, even if it lies on its
boundary. Historical uses of unbroken PT for the whole real-spectrum
sector are identified as broader terminology when discussing sources.
\subsection{Real parity from support graphs and finite traces}
\label{sec:trace-real-parity}
If $X$ has distinct real eigenvalues, a choice of signs in a real
eigenbasis decides parity. If $X$ is also symmetric, traces of words
in the original basis give an equivalent test. We give an elementary
linear bound on the word length and state the sharp cutoff.
\Cref{chap:trace-lengths} proves sharpness and compares the test
with simultaneous realification and unitary similarity.
\Cref{sec:odd-limits} treats weighted transposes and explains
the obstruction at repeated eigenvalues.

\subsubsection{Necessary odd-word identities are not sufficient in general}
If $SX=XS$, $SY=-YS$, and $S^2=I$, conjugation by $S$ multiplies any word
$w(X,Y)$ by $(-1)^{\nu_Y(w)}$, where $\nu_Y$ counts the $Y$ factors.
Trace invariance therefore gives
\begin{equation}
 \tr w(X,Y)=0\quad\text{whenever }\nu_Y(w)\text{ is odd}.
 \label{eq:odd-words-necessary}
\end{equation}
This forces $\tr Y=\tr(XY)=\tr(X^2Y)=\tr(Y^3)=0$ separately, which is
stronger than some of the combined coefficient-reality equations.

\begin{example}[Every ordinary odd-word identity can hold without real parity]
Take
\begin{equation}
 X=\diag(1,2,3),\qquad
 Y=\begin{pmatrix}0&1&1\\0&0&1\\0&0&0\end{pmatrix}.
\end{equation}
Every word containing a $Y$ is strictly upper triangular, so all such traces
vanish. Nevertheless the three nonzero edges demand mutually inconsistent
signs for a diagonal involution commuting with $X$. Thus $A=X+\mathrm{i}Y$ is not
in $\PP$, although it is upper triangular with three distinct real
eigenvalues and is therefore quasi-Hermitian.
\end{example}

\subsubsection{A graph criterion for a simple real spectrum of the real part}
The simple diagonal commutant reduces the problem to signs. For the graph equivalence compare \cite[Theorem~4.1(b)--(c)]{TamCyclic} at period two, where signed and unsigned cycle lengths have the same parity.
\begin{theorem}[Bipartite support]\label{thm:bipartite}
Suppose the \emph{real} matrix $X$ has distinct real eigenvalues. Choose
real $R$ with $R^{-1}XR=\diag(x_1,\ldots,x_n)$ and put $Y'=R^{-1}YR$.
Then $A\in\PP$ exactly when $Y'_{ii}=0$ and the undirected graph having
an edge $i-j$ whenever $Y'_{ij}\ne0$ or $Y'_{ji}\ne0$ is bipartite.
\end{theorem}
\begin{proof}
Any real matrix commuting with this diagonal $X$ is diagonal. An involution
therefore has diagonal entries $\epsilon_i\in\{1,-1\}$. Its anticommutator
with $Y'$ vanishes exactly when
$(\epsilon_i+\epsilon_j)Y'_{ij}=0$. Thus nonzero edges must join opposite
signs, diagonal entries must vanish, and a graph two-coloring is precisely
the required involution. Transform it back by $R$.
\end{proof}
Nonsymmetry of $X$ does not invalidate this graph theorem. It does change
how transposes behave in the original basis.

\subsubsection{A finite trace theorem for a symmetric and simple real part}
The next theorem gives a first cutoff valid in every size.
The optimal number of letters is given in \cref{thm:odd-exact}.
\begin{theorem}[Finite odd-word criterion]\label{thm:finite-odd}
Suppose $X=X^{\mathsf T}\in M_n(\R)$ has distinct eigenvalues and
$Y\in M_n(\R)$. Set $L_{\mathrm{pre}}(1)=1$ and $L_{\mathrm{pre}}(n)=3n-3$ for $n\geq2$.
Then $A=X+\mathrm iY$ belongs to $\PP$ if and only if
\begin{equation}
 \boxed{\tr w(X,Y,Y^{\mathsf T})=0}
 \label{eq:finite-odd}
\end{equation}
for every word of total length at most $L_{\mathrm{pre}}(n)$ containing an odd
total number of letters from $\{Y,Y^{\mathsf T}\}$.
\end{theorem}
\begin{proof}
\emph{Necessity.}
In a real orthonormal eigenbasis of $X$, every real involution
$\mathcal P$ commuting with $X$ is diagonal and hence symmetric.
Transposing $\mathcal P Y=-Y\mathcal P$ shows that $\mathcal P$
also anticommutes with $Y^{\mathsf T}$. Conjugation by $\mathcal P$
therefore negates every such odd word, forcing its trace to vanish
at every length.

\emph{Detecting an odd cycle.}
Work in the same basis, writing $X=\diag(x_1,\ldots,x_n)$ and $Y$
for the transformed matrix. Orthogonality preserves the transpose
operation and all the word traces. If $A\notin\PP$, the undirected
support graph of \cref{thm:bipartite} contains an odd cycle, counting
a nonzero diagonal entry as a loop. A loop at $i$ gives
$\tr(P_iY)=Y_{ii}\ne0$, where $P_i$ is the spectral projector of
$X$ at $x_i$. Interpolation expresses $P_i$ as a polynomial in $X$
of degree $n-1$, so some $\tr(X^aY)\ne0$ with $a+1\leq n$.

Otherwise take a shortest odd cycle $i_1,\ldots,i_\ell,i_1$,
where $\ell=2r+1\geq3$. Put $i_{\ell+1}=i_1$ and choose
$Z_j\in\{Y,Y^{\mathsf T}\}$ with $(Z_j)_{i_j i_{j+1}}\ne0$.
Inserting a spectral projector before each $Z_j$ gives
\[
 \tr(P_{i_1}Z_1\cdots P_{i_\ell}Z_\ell)
   =\prod_{j=1}^{\ell}(Z_j)_{i_j i_{j+1}}\ne0 .
\]
This alone gives length at most $n\ell\leq n^2$. To shorten the
words we isolate the same product using polynomials of smaller
total degree.

\emph{Distances on a shortest odd cycle.}
Every closed walk of length $\ell$ is a simple cycle. Indeed, a
repeated vertex other than the required final return splits the
walk into two shorter closed walks, one of odd length. Repeated
splitting would give a shorter odd cycle. Moreover, graph distances
between vertices of any such cycle equal their distances along
the shorter arc. A path shorter than both arcs would form two
closed walks of lengths less than $\ell$ on adjoining the respective
arcs. Their lengths have opposite parity, again a contradiction.

Write $d$ for graph distance and $D(i)=(d(i,i_1),d(i,i_2))$
on the component of the cycle. These pairs distinguish all positions
on the cycle. At distance $k$ from $i_1$, $1\leq k\leq r$, the
vertex reached towards $i_2$ has second distance $k-1$, and the
other has second distance $\min(k+1,\ell-k-1)\geq k$. Thus on
\emph{every} length-$\ell$ closed walk beginning with $i_1,i_2$,
its $j$th vertex belongs to
\[
 C_j=\{i:D(i)=D(i_j)\},\qquad 3\leq j\leq\ell .
\]
These sets are disjoint and omit $i_1,i_2$.

\emph{Interpolation on the possible vertices.}
Let $p_1(X)=P_{i_1}$ with $\deg p_1=n-1$. Choose $p_2$ equal
to one at $x_{i_2}$ and zero at all other $x_i$ except that
$x_{i_1}$ is left unrestricted. This takes degree at most $n-2$.
For $j\geq3$ take
\[
 p_j(t)=\prod_{i\in C_j\setminus\{i_j\}}
            \frac{t-x_i}{x_{i_j}-x_i}.
\]
In the expansion of $\tr(p_1(X)Z_1\cdots p_\ell(X)Z_\ell)$,
each nonzero term follows a length-$\ell$ closed walk. The first
two polynomials force the initial edge $i_1,i_2$, since loops
are absent. The remaining polynomials now select exactly $i_j$
at each position. Hence the trace equals the same nonzero edge
product as before. Expanding the polynomials gives a linear
combination of odd-word traces of lengths bounded by
\begin{align*}
 \ell+\sum_{j=1}^{\ell}\deg p_j
 &\leq \ell+(n-1)+(n-2)+\sum_{j=3}^{\ell}(|C_j|-1)\\
 &\leq \ell+(n-1)+(n-2)+(n-\ell)=3n-3 .
\end{align*}
At least one such trace is nonzero, proving sufficiency.
\end{proof}
The trace test uses only the input matrices. Eigenvalues and
interpolation enter the proof.\footnote{For the general trace-word
framework see \cite{Pearcy,Procesi} and \cref{sec:search-trace}.}
The assumptions on $X$ can themselves be checked by
\begin{equation}
 \fnorm{X-X^{\mathsf T}}^2=0,\qquad
 \det\bigl[\tr(X^{i+j})\bigr]_{i,j=0}^{n-1}>0.
\end{equation}
Under the first equation, the second is equivalent to a simple spectrum.
No diagonalizability assumption on $A$ is needed.

\paragraph{Sharp cutoff.}
The shortest uniform length in \cref{thm:finite-odd} equals $n$
for $n=1,2$. For $n\geq3$ it equals $2n$ when $n-1$ is a power
of two and $2n+1$ otherwise. For example, the first five lengths
are $1,2,6,9,10$. Both large-size lower bounds already occur for
skew-symmetric $Y$, although the upper bounds allow arbitrary
real $Y$. The proof of \cref{thm:odd-exact} in
\cref{chap:trace-lengths} analyzes cancellation among shortest
odd cycles. \Cref{fig:odd-support} illustrates the sign obstruction
and compares the two support graphs in the proof of the sharp bound.
The elementary bound above suffices for membership.

\subsection{Weighted transposes and the limits of trace tests}
\label{sec:odd-limits}

\subsubsection{A weighted-transpose extension for a nonsymmetric real part}
A change of positive metric transfers the exact cutoff of
\cref{thm:odd-exact} to the weighted transpose.
If $X$ is real and diagonalizable with distinct real eigenvalues, choose a
real positive metric $W$ satisfying $X^{\mathsf{T}}W=WX$. For example, if
$X=RDR^{-1}$ with real $R,D$, take $W=R^{-\mathsf{T}}R^{-1}$. Define
\begin{equation}
 Y^\sharp=W^{-1}Y^{\mathsf{T}}W.
\end{equation}
Conjugating by $W^{1/2}$ turns $X$ into a real symmetric simple matrix and
turns $Y^\sharp$ into the transpose of the transformed $Y$.
Real similarity transports the parity and preserves the traces
of all matched words. Thus \eqref{eq:odd-exact} is sufficient for the
alphabet $\{X,Y,Y^\sharp\}$. It is also optimal, since $W=I$ and
symmetric $X$ include all the extremal examples. Even for a prescribed
$W>0$, conjugating those examples back by $W^{-1/2}$ preserves every
matched trace. This test requires the additional positive metric $W$.

\subsubsection{Why transpose-word identities do not suffice for repeated eigenvalues}
\begin{example}[An obstruction from the sign of the square]\label{ex:degenerate-obstruction}
Define real $2\times2$ matrices
\begin{equation}
 D=\begin{pmatrix}1&0\\0&-1\end{pmatrix},\quad
 F=\begin{pmatrix}0&1\\1&0\end{pmatrix},\quad
 J=\begin{pmatrix}0&1\\-1&0\end{pmatrix},
\end{equation}
and real $4\times4$ matrices
\begin{equation}
 X=\begin{pmatrix}0_2&0\\0&I_2\end{pmatrix},\qquad
 Y=\begin{pmatrix}D&D\\F&D\end{pmatrix},\qquad Q=\diag(J,J).
\end{equation}
Then $Q$ is orthogonal, $Q^2=-I$, $QX=XQ$, and $QY=-YQ$.
Orthogonality also gives $QY^{\mathsf{T}}=-Y^{\mathsf{T}}Q$. Hence \emph{all} odd-word traces in
$X,Y,Y^{\mathsf{T}}$ vanish, with no length restriction.

Nevertheless no real involution has the required action. A real $S$
commuting with $X$ is block diagonal, $\diag(B,C)$. The diagonal $Y$
blocks force $B,C$ to anticommute with $D$. The upper-right block then
forces $B=C$. The lower-left block forces this common matrix also to
anticommute with $F$. These two anticommutations give $B=tJ$ for real $t$.
Thus every real candidate has square $-t^2I$, never $I$.
\end{example}
This shows precisely why the simple-spectrum hypothesis cannot just be
removed. The matched-transpose tuple trace criterion discussed in
\cref{sec:adjoint-trace-tests} can supply an orthogonal intertwiner;
it does not by itself ensure that the intertwiner can be chosen as a
real involution. The indexed tuple framework in \cite{Jing} must be
used with this matching requirement.

\subsubsection{Polynomial certificates for a completely general real part}
For any specified real polynomial $f$, set $F=f(X)$. The two trace equations
\begin{align}
 \tr\bigl((F^2-I)^{\mathsf{T}}(F^2-I)\bigr)&=0,\label{eq:poly-involution}\\
 \tr\bigl((FY+YF)^{\mathsf{T}}(FY+YF)\bigr)&=0\label{eq:poly-anti}
\end{align}
are sufficient for membership in $\PP$. They are squared real Frobenius
norms, so they imply $F^2=I$ and $FY=-YF$; $F$ automatically commutes
with $X$. This includes nonsymmetric, degenerate, and defective $X$.

If $X$ is \emph{cyclic}, meaning $\deg m_X=n$, every commuting matrix is a
polynomial in $X$ of degree less than $n$. To see this, take a real cyclic
vector $v$. A commuting $S$ is determined by $Sv=f(X)v$; commuting then
determines its action on the basis $v,Xv,\ldots,X^{n-1}v$, so $S=f(X)$.
Thus existence of a real polynomial $f$ of degree less than $n$ satisfying
\eqref{eq:poly-involution}--\eqref{eq:poly-anti} is an \emph{exact} criterion
for cyclic $X$. For noncyclic $X$ it is only sufficient: an actual parity
can split a repeated eigenspace, whereas a polynomial in $X$ cannot.

The certificates above still involve a search for polynomial
coefficients. A limiting example explains a more fundamental
restriction on tests that use only continuous equalities.

\subsubsection{Why trace equalities alone cannot characterize real parity}
\begin{proposition}[Nonclosedness of real conjugation and parity]
\label{prop:parity-trace-closedness}
For $n\geq2$ neither $\EE$ nor $\PP$ is closed in $M_n(\C)$.
Likewise $\EE\cap\RR$ and $\PP\cap\RR$ fail to be relatively
closed in $\RR$. On either $M_n(\C)$ or $\RR$,
membership in either class cannot be characterized by a conjunction
of continuous scalar equalities on the input. In particular this
excludes simultaneous polynomial trace identities of any lengths.
\end{proposition}
\begin{proof}
For real $t$ consider
\begin{equation}
 C(t)=\begin{pmatrix}t&1+\mathrm i\\0&-t\end{pmatrix},
 \qquad \mathcal P_t=\begin{pmatrix}1&1/t\\0&-1\end{pmatrix}
 \quad(t\ne0).
 \label{eq:parity-trace-limit}
\end{equation}
For $t\ne0$ the eigenvalues are distinct and real, and direct
multiplication gives $\mathcal P_t^2=I$ and
$C(t)\mathcal P_t=\mathcal P_t C(t)^*$. Thus $C(t)\in\QQ\cap\PP$.
Its limit $C(0)=(1+\mathrm i)N_2$ is the defective matrix in
\cref{ex:defective-outside-real-witnesses}. Its two entrywise
parts both equal $N_2$, so a real intertwiner must commute and
anticommute with $N_2$. This forces $SN_2=0$, which excludes every
invertible $S$. For larger $n$ append $0_{n-2}$ to $C(t)$ and
$I_{n-2}$ to $\mathcal P_t$. The entrywise parts at the limit
still coincide and are nonzero, so the same argument applies.
The entire path has real spectrum. On either domain, any intersection
of zero sets of continuous functions is relatively closed.
\end{proof}
\Cref{thm:closure-flag,thm:closure-real} characterize all such
limits for the two real-witness classes.
The quantifiers matter. For example, the equations in
\eqref{eq:real-parity-system} involve an unknown $S$ and remain
exact. Strict inequalities and tests on restricted domains such
as the symmetric simple-$X$ locus of \cref{thm:odd-exact} are also
outside this obstruction. Moreover, the full matched traces for
$(X,X^{\mathsf T},Y,Y^{\mathsf T})$ determine the real orthogonal
orbit by the argument in \cref{sec:adjoint-trace-tests,sec:orbit-words}.
They therefore determine real parity as an orbit-invariant property.
The weaker condition of odd-word vanishing can miss the
obstruction to a square-$+I$ witness in \cref{ex:degenerate-obstruction}.

\section{Unitary similarity to the adjoint and its refinements}
\label{sec:orthogonal-adjoint-branch}
The adjoint branch is $\mathcal J\supseteq\JO\supseteq\JS$.
We first compare the unitary and real orthogonal witnesses.
The symmetric unitary restriction defines
\[
 \JS=\{A:AU=UA^\dagger,\ U\in U(n),\ U^{\mathsf T}=U\}.
\]
This condition selects the matrices admitting a real symmetric
orthogonal metric, as shown by the positive sign in
\cref{lem:adjoint-real-sign}.
These witnesses retain Euclidean information that arbitrary similarity discards. Unlike the preceding real
conjugation branch, these witnesses intertwine $A$ with $A^\dagger$.
Their real-spectrum regions remain intersections with $\RR$ and $\QQ$.

\subsection{Unitary similarity to the adjoint and Hermitian involutions}
Define the auxiliary notation
\begin{equation}
 \mathcal U_\dagger
 =\{A:\exists U\in U(n),\ AU=UA^\dagger\}.
\end{equation}
This means unitary similarity to the adjoint. It does not mean that
the state-space antilinear map $UK$ commutes with $A$.

The following theorem and its square-root proof are due to
Radjavi and Williams \cite[Theorem~3, p.~181]{RadjaviWilliams}.
\begin{proposition}[Unitary intertwiners can be replaced by Hermitian involutions]
\label{prop:unitary-adjoint-J}
For finite complex matrices, $\mathcal U_\dagger=\mathcal J$.
\end{proposition}
\begin{proof}
Suppose $AU=UA^\dagger$ with $U$ unitary. The equation and its
adjoint imply $A^\dagger U=UA$, hence
\begin{equation}
 AU^2=U^2A,\qquad A^\dagger U^2=U^2A^\dagger.
\end{equation}
Choose one unit-modulus square root for each distinct eigenvalue
of $U^2$, and let $R=f(U^2)$ be the resulting spectral function.
In finite dimension it is a polynomial in $U^2$. Thus $R$ is
unitary, $R^2=U^2$, and $R$ commutes with $A,A^\dagger,U$.
Set $M=UR^{-1}$. Then $M$ is unitary and $M^2=I$, so
$M=M^\dagger$. Moreover,
\begin{equation}
 AM=AUR^{-1}=UR^{-1}A^\dagger=MA^\dagger,
 \qquad A^\dagger M=MA.
\end{equation}
Hence $A\in\mathcal J$. Conversely, a Hermitian involution $M$
implementing $A^\dagger M=MA$ is unitary and also satisfies
$AM=MA^\dagger$, so one may take $U=M$.
\end{proof}

\paragraph{A block characterization of $\mathcal J$.}
Diagonalize an implementing Hermitian involution by a unitary change
of basis, so that it becomes $M=\diag(I_p,-I_q)$, $p+q=n$.
The equation $A^\dagger M=MA$ is then equivalent to
\begin{equation}
 \begin{gathered}
 A\in\mathcal J\quad\Longleftrightarrow\quad
 V^\dagger AV=\begin{pmatrix}H_+&B\\-B^\dagger&H_-\end{pmatrix},\\
 \text{for some }V\in U(n),\quad p+q=n,\quad H_\pm=H_\pm^\dagger.
 \end{gathered}
 \label{eq:J-unitary-block-form}
\end{equation}
Here $B$ is an arbitrary complex $p\times q$ matrix, and zero-sized
sign blocks are allowed. Indeed, equating the four blocks of
$A^\dagger M=MA$ gives precisely the displayed Hermitian diagonal
blocks and the negative-adjoint relation between off-diagonal blocks.
Conversely those relations supply the metric $M$, which transforms
back to $VMV^\dagger$. This describes all of $\mathcal J$ without
requiring real eigenvalues or diagonalizability.

\subsection{The real orthogonal subclass and its nesting}
The orthogonal subclass considered here keeps the intertwiner real:
\begin{equation}
 \boxed{\JO=\{A:\exists O\in O(n,\R),\ AO=OA^\dagger\}.}
 \label{eq:JO-definition}
\end{equation}
There is \emph{no} requirement $O^2=I$. In terms of the entrywise
real and imaginary parts $A=X+\mathrm{i}Y$ in \eqref{eq:real-imag}, its exact
criterion is
\begin{equation}
 \boxed{XO=OX^{\mathsf{T}},\qquad YO=-OY^{\mathsf{T}},\qquad OO^{\mathsf{T}}=I.}
 \label{eq:JO-real-equations}
\end{equation}
This differs from PT symmetry, which requires
$X\mathcal P=\mathcal PX$, $Y\mathcal P=-\mathcal PY$, and $\mathcal P^2=I$. Orthogonality here is a constraint
on a linear intertwiner of the adjoint, not an assertion of a
commuting antiunitary symmetry.\footnote{Simultaneous real orthogonal
trace invariants give a complete criterion for this existence question;
see \eqref{eq:search-JO-trace} and \cite{Procesi}. This does not replace
the real-involution requirement in the different class $\PP$.}

\paragraph{Preserving a transpose sign.}
In the square-root argument of \cite[Theorem~3]{RadjaviWilliams},
a prescribed transpose sign survives normalization. This is why
the adjoint classes form a chain.

\begin{lemma}[Real orthogonal replacement with a prescribed square]
\label{lem:adjoint-real-sign}
In the adjoint equation, for either $\epsilon=1$ or $\epsilon=-1$,
\begin{equation}
\begin{aligned}
 &\exists\, W\in U(n),\quad AW=WA^\dagger,\quad W^{\mathsf T}=\epsilon W\\
 &\qquad\Longleftrightarrow\quad
 \exists\, O\in O(n),\quad AO=OA^\dagger,\quad O^2=\epsilon I .
\end{aligned}
\label{eq:adjoint-both-signs}
\end{equation}
\end{lemma}
\begin{proof}
For $AW=WA^\dagger$, taking the adjoint and using unitarity gives
$A^\dagger W=WA$, so $W^{-1}$ is also an adjoint witness. Now
\[
 [A,W^2]=[A^\dagger,W^2]=0,\qquad
 (W^2)^{\mathsf T}=(\epsilon W)^2=W^2 .
\]
\emph{Preserving the sign.}
As in \cref{prop:unitary-adjoint-J}, select one square root of modulus
one for each distinct eigenvalue of $W^2$. Interpolation gives a
polynomial $f$ with $R=f(W^2)$ unitary and $R^2=W^2$.
Since transposition leaves scalar coefficients unchanged, $R^{\mathsf T}=R$.
Also $R$ commutes with $W,A,A^\dagger$. Consequently $M=WR^{-1}$
satisfies
\[
 M^2=I,\qquad M^\dagger=M,\qquad AM=MA^\dagger,\qquad
 M^{\mathsf T}=R^{-1}W^{\mathsf T}=\epsilon M .
\]
Hermiticity now gives $M^*=\epsilon M$. For $\epsilon=1$ take $O=M$.
For $\epsilon=-1$ take $O=-\mathrm i M$. In each case $O$ is
real orthogonal, intertwines the adjoint and has square $\epsilon I$.
Conversely $O^{\mathsf T}=O^{-1}=\epsilon O$, giving the required $W=O$.
In particular $\JS$ is precisely the block form
\eqref{eq:J-unitary-block-form} under a real orthogonal change of basis,
by orthogonal diagonalization of the real symmetric involution.
\end{proof}

\begin{caution}[Real orthogonal does not mean real symmetric involutory]
\label{caution:JO-real-replacement}
Even for a real orthogonal witness $O$, the spectral square root $R$
in \cref{prop:unitary-adjoint-J} can be complex. One must not
conclude that the replacement $M$ is real. For an explicit example,
\begin{equation}
 A_0=\mathrm{i}\begin{pmatrix}1&1\\-2&-1\end{pmatrix},\qquad O_0=J_0=\begin{pmatrix}0&1\\-1&0\end{pmatrix}
\end{equation}
satisfies $A_0O_0=O_0A_0^\dagger$ with $O_0$ real orthogonal
and $O_0^2=-I$. The real symmetric solutions of
$A_0M=MA_0^\dagger$ are exactly
\begin{equation}
 M=t\begin{pmatrix}1&-1\\-1&2\end{pmatrix}.
\end{equation}
The off-diagonal entry of $M^2$ is $(M^2)_{12}=-3t^2$,
so $M^2=I$ would require $t=0$, which gives $M=0$.
Thus the class obtained by requiring a
\emph{real symmetric involutory} adjoint intertwiner is strictly
smaller than $\JO$. In particular, one cannot impose $O^2=I$
on the defining real orthogonal intertwiner without changing the class.
By \cref{lem:adjoint-real-sign} this smaller class is exactly $\JS$.
\end{caution}

\begin{proposition}[Position of the adjoint branch]
\label{prop:JO-hierarchy}
For $n\geq2$,
\begin{equation}
 \HH\subsetneq\JS\subsetneq\JO\subsetneq\mathcal J=\mathcal U_\dagger
 \subseteq\GG.
 \label{eq:JO-chain}
\end{equation}
The last inclusion is strict for $n\geq3$, while
$\mathcal J=\GG=\CC$ for $n=2$.
The comparisons with the spectral and real conjugation branches are
treated in \cref{sec:branch-pair-R-J,sec:branch-pair-E-J}.
\end{proposition}
\begin{proof}
For a Hermitian matrix take the symmetric unitary witness $I$.
\Cref{lem:adjoint-real-sign,caution:JO-real-replacement} give
$\JS\subseteq\JO$ and a strict separation in size two.
Every real orthogonal witness is unitary, and the Hermitian
involution of \cref{prop:unitary-adjoint-J} is a metric for
\cref{thm:pseudo}. We prove the remaining separations and the
low-dimensional equality below.

First, let
\begin{equation}
 B=\begin{pmatrix}\mathrm{i}&1-\mathrm{i}\\1+\mathrm{i}&-\mathrm{i}\end{pmatrix},\qquad
 M_B=\frac1{\sqrt2}\begin{pmatrix}0&1-\mathrm{i}\\1+\mathrm{i}&0\end{pmatrix}.
 \label{eq:JO-excluded-real-spectrum}
\end{equation}
Here $B^2=I$, $M_B=M_B^\dagger$, $M_B^2=I$, and
$BM_B=M_BB^\dagger$. Thus $B\in\mathcal J$.
To solve $BO=OB^\dagger$ over real matrices, write
\begin{equation}
 X_B=\begin{pmatrix}0&1\\1&0\end{pmatrix},\qquad
 Y_B=\begin{pmatrix}1&-1\\1&-1\end{pmatrix}.
\end{equation}
The first equation in \eqref{eq:JO-real-equations} gives
$O=\left(\begin{smallmatrix}a&b\\b&a\end{smallmatrix}\right)$;
the second forces $a=b$. All real adjoint intertwiners are therefore
\begin{equation}
 O=a\begin{pmatrix}1&1\\1&1\end{pmatrix},
\end{equation}
which are singular. Thus $B\in\mathcal J\setminus\JO$,
proving the strict orthogonal refinement.

For $\HH\subsetneq\JS$, let
\begin{equation}
 \wmat{013B|B}=J_0+\mathrm{i}D=\begin{pmatrix}\mathrm{i}&1\\-1&-\mathrm{i}\end{pmatrix},\qquad
 J_0=\begin{pmatrix}0&1\\-1&0\end{pmatrix},\quad
 D=\diag(1,-1).
 \label{eq:JO-included-nonreal}
\end{equation}
The symmetric real orthogonal matrix $O=\sigma_x$ satisfies
$\wmat{013B|B}O=O(\wmat{013B|B})^\dagger$.
The matrix $\wmat{013B|B}$ is not Hermitian, so this inclusion
is strict as well.

These examples, including $A_0$ above, extend to every higher dimension by adjoining
distinct real scalar blocks outside their spectra. The disjoint
spectra force the corresponding off-diagonal intertwiner blocks
to vanish, so none of the obstructions disappears.

For strictness of $\mathcal J\subseteq\GG$ in dimension three, take
\begin{equation}
 T(e)=\begin{pmatrix}1&e&e\\-e&2&e\\-e&-e&3\end{pmatrix},
 \qquad 0<e\leq1/\sqrt3.
 \label{eq:intersections-real-triangle}
\end{equation}
Its eigenvalues are $2,2\pm\sqrt{1-3e^2}$. For strict inequality
it belongs to $\QQ\subseteq\GG$, but an implementing Hermitian
involution would have to commute with the distinct diagonal
Hermitian part and anticommute with all three nonzero couplings
of the skew-Hermitian part. Its diagonal signs would need to be
opposite on all three edges, which is impossible. Thus
$T(e)\notin\mathcal J$. Real scalar extensions give every $n\geq3$.

For $n=2$, a real characteristic polynomial gives
$A=aI+(\bm h+\mathrm{i}\bm g)\cdot\bm\sigma$ with
$a\in\R$, $\bm h,\bm g\in\R^3$ and $\bm h\cdot\bm g=0$.
If $\bm h\ne0$, choose
$M=(\bm h/|\bm h|)\cdot\bm\sigma$; otherwise choose
any unit real $\bm p\perp\bm g$ and set
$M=\bm p\cdot\bm\sigma$. Pauli multiplication gives
$M^\dagger=M$, $M^2=I$ and
$A^\dagger M=MA$. Hence
$\mathcal J=\CC=\GG$ in dimension two.
\end{proof}

In dimension one the adjoint classes reduce to real scalars.

\subsection{Fixed real orthogonal intertwiners in dimensions two and three}
\label{sec:JO-fixed-blocks}
For a prescribed $O\in O(n,\R)$, put
\begin{equation}
 \mathcal F_O=\{A:AO=OA^\dagger\}.
\end{equation}
Every solution commutes with $O^2$. If $O=O^{\mathsf{T}}$, then $O^2=I$
and $\mathcal F_O$ is exactly the $O$-self-adjoint space. In
particular $O=\pm I$ gives $\HH$; other signatures give fixed
indefinite-metric spaces.

In dimension two the nonsymmetric alternatives are rotations
$R_\theta=\cos\theta I+\sin\theta J_0$, where
$J_0=\left(\begin{smallmatrix}0&1\\-1&0\end{smallmatrix}\right)$.
If $\sin2\theta\ne0$, $O$ is a polynomial in $O^2$. Hence $A$
commutes with $O$, and the defining equation forces $A=A^\dagger$.
The exceptional rotations are $O=\pm J_0$. Solving their real and
imaginary equations gives precisely
\begin{equation}
 A=\alpha I_2+\mathrm{i}Y_0,\qquad
 Y_0=\begin{pmatrix}b&m+k\\m-k&-b\end{pmatrix},
 \qquad \alpha,b,m,k\in\R.
 \label{eq:JO-quarter-two-form}
\end{equation}
Thus $Y_0$ is an arbitrary real traceless matrix. Multiplying the
intertwining equation by $\mathrm{i}$ also shows that the
Hermitian involution $\mathrm{i}J_0$ implements the same space.

In dimension three a nonsymmetric orthogonal matrix is, in real
orthogonal coordinates, $\diag(s,R_\theta)$ with $s=\pm1$.
For $\sin2\theta\ne0$, the same polynomial argument forces
Hermiticity. For a quarter turn, $O^2=\diag(1,-I_2)$ first forces
block diagonality, and the complete form is
\begin{equation}
 A=a\oplus B,\qquad a\in\R,\qquad
 BJ_0=J_0B^\dagger,
 \label{eq:stability-quarter-three-block}
\end{equation}
where $B$ has the two-level form \eqref{eq:JO-quarter-two-form}.
These alternatives exhaust fixed real orthogonal implementers for
$n=2,3$. They concern the given implementer; membership in $\JO$
allows that implementer to vary.

\subsection{Trace words for the unitary and orthogonal adjoint classes}
\label{sec:adjoint-trace-tests}
The criteria below use unitary equivalence for $\mathcal J$ and
simultaneous real orthogonal equivalence for $\JO$. Their classical
antecedents are \cite{Pearcy,Procesi}; the matched-letter and
compact-orbit qualifications are explained in \cref{sec:search-trace}.
In the indexed trace test \cite{Jing}, each adjoint or transpose
letter must match its counterpart. Separate closure of the two
linear spans does not ensure this matching.
In each line let $w$ range over all words of length at most
$2n^2-1$, using two letters in the first line and four in the second.
The paired-span argument in \cref{prop:new-word-tests} justifies
this common cutoff. We obtain
\begin{align}
 A\in\mathcal J\quad\Longleftrightarrow\quad&
 \tr w(A,A^\dagger)=\tr w(A^\dagger,A)\quad\text{for every }w,
 \label{eq:search-J-trace}\\
 A=X+\mathrm{i}Y\in\JO\quad\Longleftrightarrow\quad&
 \tr w(X,X^{\mathsf{T}},Y,Y^{\mathsf{T}})
 =\tr w(X^{\mathsf{T}},X,-Y^{\mathsf{T}},-Y)
 \quad\text{for every }w.
 \label{eq:search-JO-trace}
\end{align}
For \eqref{eq:search-J-trace}, apply the unitary criterion to $A$ and
$A^\dagger$, and then use $\mathcal U_\dagger=\mathcal J$.
For \eqref{eq:search-JO-trace}, the defining real equations are exactly
\begin{equation}
 (X^{\mathsf{T}},-Y^{\mathsf{T}})=(O^{\mathsf{T}}XO,O^{\mathsf{T}}YO),\qquad O\in O(n,\R).
\end{equation}
Hence it is a simultaneous real orthogonal orbit problem, with
\emph{matching indexed transpose letters}. Necessity follows by conjugating
each word. Sufficiency follows from the tuple trace criterion, or from
Procesi's generators and separation of compact real orbits.

The second criterion does not impose $O^2=I$. For $\JS$ one must
retain the symmetric restriction. The real symmetric row of
\cref{tab:matched-tests} gives an exact linear system followed by
a rank calculation.
The real conjugation branch in \cref{sec:real-conjugation-branch}
uses entrywise conjugation rather than the adjoint. The next section
retains entrywise conjugation but imposes unitarity on its witness.

\section{Antiunitary symmetry and its two refinements}
\label{sec:antiunitary-branch}
The third branch below $\GG$ returns to $AU=UA^*$, now with a unitary
witness. It therefore describes commuting antiunitary symmetries,
rather than the adjoint relation of \cref{sec:orthogonal-adjoint-branch}.
We first treat the involutory case $\US\subseteq\UA$ and then
the real orthogonal case $\UO\subseteq\UA$.

\subsection{Definitions and unitary real forms}
Define
\begin{equation}
 \boxed{\UA=\{A:\exists U\in U(n),\ AU=UA^*\}.}
 \label{eq:UA-definition}
\end{equation}
Thus $A\in\UA$ means that $A$ commutes with an antiunitary
$\Theta=UK$, or equivalently that $A$ is unitarily similar to
$A^*$. The star is entrywise conjugation. This is a known unitary
orbit condition, directly studied in \cite{IkramovReal,IkramovConjugate,IkramovRecognition};
its introduction into our dictionary is not a claim of a new class
in the literature. Neither $UU^*=I$ nor
reality of $U$ is imposed.

Define the involutory antiunitary-symmetric class by
\[
 \US=\{A:\exists U\in U(n),\ U^{\mathsf T}=U,\ AU=UA^*\}.
\]
Symmetry and unitarity constrain the intertwiner $U$; they impose
neither condition on $A$ itself. This class consists exactly of
matrices unitarily similar to real matrices
\cite[Theorem~1]{IkramovReal}. Indeed a commuting antiunitary involution has an orthonormal
fixed real basis, and conversely $A=VRV^\dagger$, $R$ real,
has witness $U=VV^{\mathsf T}$. The analogous unitary orbit for
transpose symmetry is $\VS$, discussed in \cref{sec:intertwiner-comparison}.
For unitary $U$, the symmetry condition
$U^{\mathsf T}=U$ is equivalent to $UU^*=I$, which means $(UK)^2=I$; it
does not require $U^2=I$ or real entries of $U$.

\subsection{Decomposition by the antiunitary square}
For the real and quaternionic alternatives see \cite[Theorems~4.1--4.2 and Corollary~4.1]{SergeichukQuiver} and \cite{IkramovReal,IkramovRecognition}. The proof works directly with the square of the given antiunitary, including reducible cases.
\begin{proposition}[Real and quaternionic square sectors]
\label{prop:UA-criteria}
Every member of $\UA$ is unitarily equivalent to a direct sum
of a real matrix and a quaternionic-representation matrix
\begin{equation}
 \Phi(B,C)=\begin{pmatrix}B&C\\-C^*&B^*\end{pmatrix}.
 \label{eq:UA-real-quaternionic}
\end{equation}
Either summand may be absent. This is an existence decomposition,
not a unique irreducible canonical form.
\end{proposition}
\begin{proof}
Let $\Theta=UK$ commute with $A$.
The unitary $V=\Theta^2=UU^*$ commutes with $A,A^\dagger$.
The antiunitary $\Theta$ sends its $\lambda$ eigenspace to its
$\lambda^*$ eigenspace. On the $+1$ sector it is a conjugation,
giving a real block. On the $-1$ sector it is an antiunitary of
square $-I$; an orthonormal paired basis gives
\eqref{eq:UA-real-quaternionic}. For each nonreal conjugate pair
of square eigenvalues, choose an orthonormal basis $e_j$ on one
sector and $f_j=\Theta e_j$ on the other. Since $A\Theta=\Theta A$,
the two restrictions are $D$ and $D^*$ in these bases.
The block $D\oplus D^*$ admits the commuting conjugation that
swaps the two sectors and conjugates coordinates, so it too lies in $\US$. Combining the real blocks proves the assertion.
\end{proof}

\paragraph{Spin-$\tfrac12$ time reversal and Kramers pairs.}\label{phys:spin}
The sign of the square matters for a prescribed physical symmetry.
Choose real orbital basis functions and a spin basis diagonalizing
$\sigma_z$. Physical spin-$\tfrac12$ time reversal can be written
\[
 \Theta_{\rm s}=YK,\qquad
 Y=I_m\otimes\mathrm i\sigma_y,\qquad
 \mathrm i\sigma_y=\begin{pmatrix}0&1\\-1&0\end{pmatrix}.
\]
Here $Y$ is real orthogonal and skew-symmetric. Thus
$\Theta_{\rm s}^2=YY^*=-I$, whereas the coordinate conjugation
$\mathcal T=K$ fixed in \cref{sec:PT-conventions} squares to $I$.
A matrix commuting with $\Theta_{\rm s}$ lies in $\UO$ and in the
auxiliary class $\Uskew$ of \cref{sec:skew-families}.

For $Av=\mu v$ and $A\Theta_{\rm s}=\Theta_{\rm s}A$ we have
$A\Theta_{\rm s}v=\mu^*\Theta_{\rm s}v$. If $\mu$ is real, the two
vectors belong to the same eigenspace and are orthogonal, since
\[
 -\langle\Theta_{\rm s}v,v\rangle
 =\langle\Theta_{\rm s}v,\Theta_{\rm s}^2v\rangle
 =\langle\Theta_{\rm s}v,v\rangle .
\]
Their span is invariant, and antiunitarity preserves its orthogonal
complement inside the eigenspace. Repeating the argument gives even
geometric multiplicity. For Hermitian $A$ this is Kramers degeneracy
\cite{Kramers1930,Wigner1932,RobertsKramers}. For a nonreal
eigenvalue the partner can lie at a different eigenvalue, as
$\diag(\mathrm i,-\mathrm i)$ shows for $m=1$.

For an explicit splitting, use Pauli matrices $\tau_j$ on two
orbitals and $\sigma_j$ on spin. Let $\epsilon,t,\lambda,b$ be real,
$\rho=\sqrt{\epsilon^2+t^2}>0$ and $\lambda\ne0$. Take
\[
 C=\epsilon\tau_z+t\tau_x,\qquad
 H_b=C\otimes I_2+\lambda\tau_y\otimes\sigma_z+b I_2\otimes\sigma_z .
\]
The imaginary hopping changes sign with the spin and $b$ is a
Zeeman energy. Conjugation reverses $\tau_y$, and $\mathrm i\sigma_y$
reverses $\sigma_z$ by similarity. Hence
$\Theta_{\rm s} H_b\Theta_{\rm s}^{-1}=H_{-b}$.
In the spin sector with $\sigma_z$ eigenvalue $q=\pm1$, the orbital part after
subtracting $qbI_2$ is $C+q\lambda\tau_y$. It has trace zero and
square $(\rho^2+\lambda^2)I_2$ by Pauli anticommutation. The four
energies are therefore
\[
 qb\pm E,\qquad E=\sqrt{\rho^2+\lambda^2},\qquad q=\pm1 .
\]
At $b=0$ there are two doublets. For $0<|b|<E$ the spectrum is
simple, excluding \emph{every} commuting antiunitary of square $-I$.

Yet $\mathcal P=(C/\rho)\otimes I_2$ is a real symmetric orthogonal
involution. It commutes with the first and last terms of $H_b$ and
anticommutes with the middle one. Thus $\mathcal P H_b^*\mathcal P=H_b$
for every $b$. Hermiticity gives $\JS$ via $I$ and
$H_b^{\mathsf T}=H_b^*$ makes $\mathcal P$ a transpose witness as
well. Since $\lambda\ne0$, $H_b$ is not real. Its code
$\wcode{533B|B}$ stays fixed as the Kramers pairs split. This is the
distinction in \cref{sec:fixed-structures} between a prescribed time
reversal and existence of a symmetry of the allowed type.

\subsection{Nesting and low-dimensional equalities}
Montag and Kunst \cite[Eqs.~(6)--(7), Theorems~2.3--2.4]{MontagKunst}
call the conditions $\US$ and $\mathcal J$ PT symmetry and
pseudo-Hermitian symmetry, respectively. In their convention both
imply $\GG$ and both coincide with it at size two. With $K$ fixed,
our $\PP$ instead requires a real involution, which is an additional
restriction on the choice of coefficient in $\GG$.\footnote{In
\cite[Eqs.~(11)--(12)]{MontagKunst}, iterating the two intertwining
equations gives $[A,UU^*]=[A,W^2]=0$. Neither product must equal
$I$ for that particular choice. For $A=I_2$, choose
$U=\left(\begin{smallmatrix}0&1\\-1&0\end{smallmatrix}\right)$
and $W=\mathrm iI_2$. Both products are $-I_2$, although the identity
works for both equations. The existence statements follow from
\cref{prop:unitary-adjoint-J,prop:UA-position}.}

A size-four counterexample to $\US=\UA$ appears in
\cite{IkramovConjugate}. We give different witnesses and derive
the low-dimensional inclusions directly.
\begin{proposition}[Position and dimension-dependent containments]
\label{prop:UA-position}
\label{prop:hierarchy-UAp-UA-gap}
In every dimension,
\begin{equation}
 \HH\cup\PTO\subseteq\US\subseteq\UA\subseteq\GG.
 \label{eq:UA-universal-chain}
\end{equation}
More precisely:
\begin{enumerate}[label=(\roman*)]
\item For $n=1$, $\UA=\US=\GG=\R$.
\item For $n=2$,
\[
 \US=\UA=\mathcal J=\GG=\CC,\qquad
 \EE\subsetneq\UA,
 \quad\PP\subsetneq\UA,\quad\JO\subsetneq\UA.
\]
\item For $n=3$,
\[
 \JO\subsetneq\mathcal J\subsetneq\UA=\US\subsetneq\GG=\CC.
\]
\item For every $n\geq4$, $\US\subsetneq\UA\subsetneq\GG$.
\end{enumerate}
\end{proposition}
\begin{proof}
Hermitian matrices are unitarily diagonalizable with real entries.
For $\PTO$, take the unitary antiunitary coefficient
$U=\mathcal P$, which satisfies $UU^*=I$. Invertible
antilinear symmetry gives $\UA\subseteq\GG$.

For the two-dimensional equality with $\GG$, use the Pauli
form $A=aI+(\bm h+\mathrm i\bm g)\cdot\bm\sigma$, where
$a$ is real and $\bm h\cdot\bm g=0$, as in the proof of
\cref{prop:JO-hierarchy}. A unitary rotation of Pauli axes
places $\bm h$ on the $z$ axis and $\bm g$ on the $y$ axis.
Then $h\sigma_z+\mathrm i g\sigma_y$ is a real matrix.
The vanishing-vector cases are handled by choosing either
unused axis freely. Thus every two-dimensional $\GG$ member lies in $\US$, including defective ones.

For the containment $\mathcal J\subseteq\US$ through
dimension three, diagonalize an implementing Hermitian involution.
Writing $A=H+\mathrm iG$, its equations make $H$ block diagonal
and $G$ off block diagonal. If both signs occur at $n\leq3$,
one sign block has dimension one. Unitarily diagonalize both
Hermitian blocks of $H$. The remaining off-block couplings
form a star, so diagonal phases make them all real. Multiplying
the coordinates in one sign block by $\mathrm i$ then makes
$A$ real. If only one sign occurs, $A$ is Hermitian. The same
argument works in any dimension whenever a Hermitian involutory
metric $M$ with $A^\dagger M=MA$ has signature $(1,n-1)$ or
$(n-1,1)$. The involutory condition $M^2=I$ is essential to this
argument; the signature of an arbitrary indefinite metric alone
is insufficient.

Finally \cref{prop:UA-criteria} shows $\UA=\US$ for
$n\leq3$: any quaternionic block then has size at most two;
its scalar quaternion representation is normal with conjugate
eigenvalues and is covered by the preceding two-dimensional
argument. The strict inclusions $\EE,\PP,\JO\subsetneq\UA$
at size two follow from their strict inclusions in $\GG$ already
proved in \cref{eq:ER-chain,prop:JO-hierarchy}. At size three,
the real triangle $T(e)$ in \eqref{eq:intersections-real-triangle}
lies in $\US\setminus\mathcal J$, proving $\mathcal J\subsetneq\US$.
The two certificates below prove $\UA\subsetneq\GG$ from size
three and $\US\subsetneq\UA$ from size four. Adjoining disjoint
real scalar blocks preserves these obstructions: the intertwining
equations force off-block entries to vanish.

\emph{Strictness of $\UA\subseteq\GG$ from dimension three.}
The matrix
\begin{equation}
 \wmat{3200|S}=\begin{pmatrix}1&1&\mathrm i\\0&2&1\\0&0&3\end{pmatrix}
 \label{eq:UA-PT-separation-three}
\end{equation}
has distinct real eigenvalues $1,2,3$, hence belongs to $\GG$.
However,
\[
 \tr((\wmat{3200|S})^2(\wmat{3200|S})^\dagger)=48-\mathrm i.
\]
If $A$ were unitarily similar to $A^*$, invariance of this trace
under simultaneous unitary conjugation would make it equal to
its complex conjugate. Thus $\wmat{3200|S}\notin\UA$.
The general trace test is given in \eqref{eq:UA-trace} below.
For completeness put $A=\wmat{3200|S}$ and take
\begin{equation}
 \mathcal P_3=\begin{pmatrix}1&0&-1\\0&1&-2\\0&0&-1\end{pmatrix},
 \qquad V=\frac1{\sqrt{10}}\begin{pmatrix}
 2&-2&1+\mathrm i\\-2&-1-\mathrm i&2\\1+\mathrm i&2&2
 \end{pmatrix}.
 \label{eq:UA-PT-certificate-three}
\end{equation}
Direct multiplication gives $\mathcal P_3^2=I$, $A\mathcal P_3=\mathcal P_3 A^*$,
$V^{\mathsf T}=V$, $VV^\dagger=I$ and $AV=VA^{\mathsf T}$.
A real orthogonal transpose witness would satisfy
$E_{13}O=OE_{31}$ by the imaginary parts, hence $Oe_3=\pm e_1$
for the standard basis vectors. The real parts would then give
$X_{11}=X_{33}$ by $X=OX^{\mathsf T}O^{\mathsf T}$, contradicting
$1\ne3$. Thus the transpose digit is $\sqdepth$. The unpaired
off-diagonal entries exclude $\QD$. Failure of $\UA$ excludes
both $\PTO$ and, in this size, $\mathcal J$ by the containment
just proved. This verifies the full code.

\emph{Strictness of $\US\subseteq\UA$ from dimension four.}
Let $Z=\diag(1,-1)$, $J_0=\left(\begin{smallmatrix}0&1\\-1&0\end{smallmatrix}\right)$ and
\begin{equation}
 \wmat{013O|B}=\begin{pmatrix}I_2+\mathrm iZ&I_2\\-I_2&2I_2+J_0\end{pmatrix},
 \qquad U=\diag(J_0,J_0).
 \label{eq:UA-minus-without-plus}
\end{equation}
Then $\wmat{013O|B}U=U(\wmat{013O|B})^*$ and $UU^*=U^2=-I$.
Its joint commutant with its adjoint is scalar: commuting with
the Hermitian part $\diag(I_2,2I_2)$ makes a commuting matrix
block diagonal; the off-diagonal $I_2$ forces both diagonal
blocks equal, and commuting with both $Z$ and $J_0$ makes that
block scalar. If a commuting antiunitary involution existed,
its product with $UK$ would be a commuting unitary and thus
scalar, contradicting their opposite square signs. Hence
$\wmat{013O|B}\in\UA\setminus\US$, proving sharp onset at four.
\end{proof}

\subsection{Membership tests}
\subsubsection{A finite trace-word test for $\UA$}
The comparison with $A^*$ is classical
\cite{Pearcy,IkramovReal}. For the cutoff we use the paired-span
argument in \cref{prop:new-word-tests}.
For fixed $n$,
\begin{equation}
 \boxed{A\in\UA\iff
       \operatorname{Im}\tr w(A,A^\dagger)=0
       \quad\hbox{for every word }|w|\leq2n^2-1.}
 \label{eq:UA-trace}
\end{equation}
The finite unitary trace criterion compares $A$ and $A^*$.
The paired adjoint letter for $A^*$ is $A^{\mathsf T}$, and
$\tr w(A^*,A^{\mathsf T})=(\tr w(A,A^\dagger))^*$.
This proves \eqref{eq:UA-trace}, with exactly the two-letter
bound already used in \eqref{eq:search-J-trace}.

\subsubsection{An exact finite test for the involutory antiunitary-symmetric class}
\label{sec:UAp-test}
The symmetric-unitary characterization is \cite[Theorem~1]{IkramovReal}. The following real polynomial formulation is a direct expansion of it.
Write $A=X+\mathrm iY$ with $X,Y$ real. Define
\begin{equation}
 \begin{aligned}
 \mathsf U_{\mathrm S}(A):\quad &\exists V,W\in M_n(\R):\quad
 V^{\mathsf T}=V,\quad W^{\mathsf T}=W,\\
 &V^2+W^2=I,\qquad [V,W]=0,\\
 &[X,V]=YW+WY,\qquad [X,W]=-YV-VY.
 \end{aligned}
 \label{eq:UAp-finite-predicate}
\end{equation}
Then $A\in\US$ if and only if $\mathsf U_{\mathrm S}(A)$ holds.
Indeed $U=V+\mathrm iW$ is symmetric; its unitarity is exactly
the second line, and $AU=UA^*$ is exactly the third.
Thus this is a finite real polynomial feasibility test for arbitrary
matrices, including defective ones. It complements the finite
trace-word criterion for $\UA$; trace reality alone does not
remove the quaternionic obstruction from dimension four onward.
The witnesses for $\mathsf U_{\mathrm S}$ and for other class predicates
are independent unless a common witness is explicitly required.
An equivalent rank test via symmetric solutions of $AZ=ZA^*$ is
derived in \cref{sec:matched-tests}.

\subsubsection{An exact phase criterion when the Hermitian part is simple}
Write $A=H+\mathrm iG$ with $H,G$ Hermitian. Choose a unitary
basis with $H=\diag(h_1,\ldots,h_n)$ and distinct real $h_j$.
Then $A\in\UA$ if and only if
\begin{equation}
 G_{ii}=0,\qquad
 \prod_{r=1}^{k}\left(-\frac{G_{i_r i_{r+1}}}
 {G_{i_r i_{r+1}}^*}\right)=1
 \quad\hbox{on every oriented nonzero-edge cycle},
 \quad i_{k+1}=i_1.
 \label{eq:UA-phase-cycles}
\end{equation}
To prove this, antiunitary commutation gives
$\Theta H=H\Theta$, $\Theta G=-G\Theta$. Simplicity of $H$
forces $\Theta=DK$ with $D=\diag(d_i)$, $|d_i|=1$.
Its equations are $G_{ij}d_j=-d_iG_{ij}^*$, so the ratios
$d_i/d_j=-G_{ij}/G_{ij}^*$ must have product one around every
cycle. Conversely, choose a root phase in each support component
and propagate these ratios along a spanning tree. The cycle
conditions make the assignment consistent on every remaining edge.
This construction has $DD^*=I$, so simple $H$ also implies
$\UA$ membership is equivalent to $\US$ membership.
This concerns the Hermitian part $H$, not the entrywise real
part $X$ of the earlier real-parity graph criterion.

\subsection{A real orthogonal coefficient for the antiunitary symmetry}
\label{sec:real-antiunitary}
The two restrictions on $U$ in $AU=UA^*$ have different meanings.
Symmetry of $U$ gives $(UK)^2=I$. Reality of $U$ gives $U=O\in O(n)$
and $(OK)^2=O^2$, with no restriction to the positive sign. Thus
\[
 \UO=\{A:AO=OA^*\text{ for some }O\in O(n)\}.
\]
A \emph{single} witness that is both real orthogonal and symmetric
is precisely an orthogonal parity. Separate witnesses for two properties
need not give one with both.

\begin{proposition}[The common real and unitary witness]\label{prop:real-antiunitary}
For $n\geq2$,
\[
 \PTO\subsetneq\UO\subsetneq\EE\cap\UA .
\]
Neither $\UO$ nor $\PP$ contains the other.
\end{proposition}
\begin{proof}
Orthogonal parity supplies a witness for $\UO$, and an orthogonal
witness is simultaneously real invertible and unitary. To separate
these conditions, vary the example in \cref{ex:negative-square}. Put
\[
 X_t=\begin{pmatrix}0&t\\-1/t&0\end{pmatrix},\qquad
 Z=\diag(1,-1),\qquad A_t=X_t+\mathrm i Z,\qquad t>0 .
\]
A real witness must anticommute with $Z$, so is off-diagonal.
Commutation with $X_t$ then forces it to be $bX_t$ with $b\in\R$.
Its square is $-b^2I$, excluding $\PP$. Since
$X_t^{\mathsf T}X_t=\diag(t^{-2},t^2)$, an orthogonal choice exists
exactly at $t=1$. Yet $A_t^2=-2I$ and $\tr A_t=0$, so $A_t\in\GG=\UA$
in dimension two. Thus $t=1$ separates $\UO$ from $\PTO$ and
$t=2$ separates $\EE\cap\UA$ from $\UO$. In fact the exchange matrix
$F$ satisfies $A_tF=FA_t^\dagger$ for every $t$. Since $F$ is real
symmetric and orthogonal, both examples have $j=3$. Their codes
agree in the first three slots and differ on both diamonds, as
verified in \cref{ex:fullcode-At}.

In the reverse direction, the real conjugation witnesses for
\eqref{eq:UA-oblique-two} are the multiples of $\mathcal P_2$.
Indeed, anticommutation with the imaginary part $E_{12}$ gives
$\left(\begin{smallmatrix}a&b\\0&-a\end{smallmatrix}\right)$, and
commutation with the real part gives $b=-2a$. No multiple is orthogonal.
In larger sizes adjoin distinct real scalars outside the original
spectrum. Spectral separation makes the intertwiners block diagonal,
so all exclusions persist.
\end{proof}
For arbitrary size, the real solution space in \cref{tab:matched-tests}
and the odd-word criterion \eqref{eq:UO-trace} give two ways of
deciding $\UO$. We prove them together with the corresponding
transpose-branch tests after comparing the witness restrictions.

\section{Transpose symmetry and comparison of the branches}
\label{sec:complex-symmetric}
The transpose branch has upper class $\VT$ and lower class $\CSym$.
We begin with the lower class to distinguish changing basis by general
similarity from changing an orthonormal basis.
\subsection{What complex symmetry contributes}
The class $\CSym=\{A:A^{\mathsf{T}}=A\}$ provides a useful comparison because
complex symmetry constrains entries while allowing every complex
Jordan structure. Every complex matrix is similar to a complex-symmetric
representative; this is general similarity, which need not preserve a
prescribed metric or the fixed-coordinate parity conditions.
\Cref{lem:symmetric-similarity} below proves this, together with the
orthogonal similarity of similar symmetric matrices. Thus complex
symmetry alone gives neither spectral reality nor diagonalizability.
For example, $\mathrm{i}I\notin\CC$, and the defective endpoint
$A_{\gamma=1}$ of \eqref{eq:gamma-model} is symmetric. A finer
conjugate-Jordan obstruction, a symmetric matrix in $\CC\setminus\GG$, is
constructed with the other intersection witnesses in
\cref{eq:symmetric-Jordan-mismatch}.

The defining adjoint identity and Hermitian intersection are
\begin{equation}
 A^\dagger=A^{*}=KAK\quad(A\in\CSym),\qquad
 \CSym\cap\HH=\RSym.
\end{equation}
Here $K$ relates $A$ to its adjoint; a commuting antilinear symmetry
still requires a separate condition. The parameter counts are
collected with the other counts in \cref{sec:symmetric-counts}.

\begin{lemma}[Symmetric representatives and orthogonal similarity]
\label{lem:symmetric-similarity}
Every complex matrix is similar to a complex-symmetric matrix.
Moreover, two similar complex-symmetric matrices are already
complex-orthogonally similar.
\end{lemma}
\begin{proof}
Let $F_m$ be the reversal matrix and write
\begin{equation}
 Q_m=\tfrac12(I+F_m)+\tfrac{\mathrm{i}}2(I-F_m),
 \qquad Q_m^{\mathsf{T}}Q_m=F_m.
\end{equation}
The identity $J_m(\lambda)^{\mathsf{T}}F_m=F_mJ_m(\lambda)$ shows that
$Q_mJ_m(\lambda)Q_m^{-1}$ is symmetric. Applying this construction
to each Jordan block proves the first assertion.

For the second, suppose $A=A^{\mathsf{T}}$, $B=B^{\mathsf{T}}$, and $AS=SB$ with $S$
invertible. Then $G=S^{\mathsf{T}}S$ is nonsingular symmetric and commutes
with $B$. A nonsingular complex matrix has a polynomial square root:
choose square-root branches at its finitely many nonzero eigenvalues
and use Hermite interpolation to match the derivatives through the
Jordan-block orders. Thus $R=p(G)$ satisfies $R^2=G$, $R^{\mathsf{T}}=R$ and
$RB=BR$. The matrix $O=SR^{-1}$ satisfies
\begin{equation}
 O^{\mathsf{T}}O=R^{-1}GR^{-1}=I,\qquad AO=OB.
\end{equation}
This is orthogonal similarity over $\C$. It differs from unitary
similarity and from Takagi unitary congruence, which concerns singular
values rather than spectral diagonalization.
\end{proof}

If a complex-symmetric matrix is diagonalizable, its eigenspaces for
different eigenvalues are orthogonal under the bilinear form $u^{\mathsf{T}}v$.
This form is nondegenerate on each eigenspace: a vector orthogonal to its
own eigenspace and all the others would be orthogonal to the whole space.
Each nondegenerate complex symmetric bilinear form admits an orthonormal
basis. Therefore
\begin{equation}
 A=ODO^{\mathsf{T}},\qquad O^{\mathsf{T}}O=I,
 \label{eq:symmetric-orthogonal-diagonalization}
\end{equation}
with $D$ diagonal. Here complex orthogonal does not mean unitary, and the
diagonal entries of $D$ need not be real.

\subsection{Symmetric unitary and real orthogonal witnesses}
\label{sec:intertwiner-comparison}
The transpose branch starts from unitary equivalence to the transpose
(UET). The next level allows two restrictions on the coefficient.
Write $AW=W F(A)$ with $W$ unitary. The columns below always restrict
$W$, even when different letters are used for it in the definitions.
\begin{equation}
\begin{array}{c|cccc}
 F(A) & \text{unitary} & W^{\mathsf T}=W &
 W^{\mathsf T}=-W & W\text{ real}\\ \hline
 A^*           &\UA        &\US &\Uskew &\UO\\
 A^{\mathsf T} &\VT        &\VS &\Vskew &\VO\\
 A^\dagger     &\mathcal J &\JS &\Jskew &\JO
\end{array}
\label{eq:witness-comparison}
\end{equation}
The subscript $\mathrm A$ means skew-symmetric (antisymmetric).
It refers to $W^{\mathsf T}=-W$, even in the adjoint row.
Only in the first row does $WK$ necessarily commute with $A$.

\paragraph{The transpose branch.}
A matrix is in $\VS$ exactly when it is unitarily equivalent to
a complex-symmetric matrix (UECSM) \cite[Lemma~3.3]{GarciaTener}.
Indeed, $V^{\mathsf T}=V$ and unitarity make $VK$ an antiunitary
involution. An orthonormal basis fixed by $VK$, with column matrix $L$,
gives $VL^*=L$, whence $V=LL^{\mathsf T}$. Multiplication on the
left by $L^\dagger$ and on the right by $L^*$ now gives
\[
 AV=VA^{\mathsf T}
 \quad\Longleftrightarrow\quad
 L^\dagger AL=(L^\dagger AL)^{\mathsf T}.
\]
Conversely any such $L$ supplies the symmetric unitary $V=LL^{\mathsf T}$.
Thus every Hermitian matrix lies in $\VS$ by unitary diagonalization.
Taking $V=I$ gives $\CSym\subseteq\VS\cap\VO$.
Both inclusions from $\CSym$ are strict from size two, since $E_{12}$
is nonsymmetric and the exchange matrix intertwines it with its transpose.
Extend the exchange by the identity in higher dimensions.

\begin{proposition}[Why the adjoint branch is a chain]
\label{prop:intertwiner-asymmetry}
In the adjoint equation, the equivalence
\eqref{eq:adjoint-both-signs} holds for both transpose signs.
In particular $\JS,\Jskew\subseteq\JO$, and for every $n\ge2$
\[
 \HH\subsetneq\JS\subsetneq\JO\subsetneq\mathcal J.
\]
For conjugation and transposition, neither transpose sign on a unitary
witness guarantees a real orthogonal witness.
\end{proposition}
\begin{proof}
\emph{Which square commutes with $A$?}
If $AW=WA^*$, conjugation gives $A^*W^*=W^*A$.
If $AW=WA^{\mathsf T}$, transposition gives
$W^{\mathsf T}A^{\mathsf T}=AW^{\mathsf T}$, hence
$A^{\mathsf T}W^*=W^*A$ by unitarity. In either case
$AWW^*=WW^*A$. When $W^{\mathsf T}=\epsilon W$ this commuting
product is already $\epsilon I$. This identity alone does not imply $[A,W^2]=0$.

For $AW=WA^\dagger$, in contrast, $W^2$ commutes with both
$A$ and $A^\dagger$. By \cref{lem:adjoint-real-sign} this permits
the square-root normalization while preserving the transpose sign.
Thus both $\JS$ and $\Jskew$ lie in $\JO$.

\emph{Strict adjoint inclusions.}
The identity works for every Hermitian matrix. The real $E_{12}$
in size two has the exchange witness and is non-Hermitian.
The matrix $A_0$ of \cref{caution:JO-real-replacement} belongs to
$\Jskew$ but has no real symmetric involutory witness, hence lies
outside $\JS$. Finally \eqref{eq:JO-excluded-real-spectrum} lies in
$\mathcal J\setminus\JO$. Adjoining distinct real scalars disjoint from
the original spectrum preserves these three separations by block
diagonality of every intertwiner.

\emph{Failure in the other two rows.}
Set
\[
 B=\begin{pmatrix}\mathrm i&1\\0&-\mathrm i\end{pmatrix},\qquad
 U=\frac1{\sqrt5}\begin{pmatrix}1&-2\mathrm i\\-2\mathrm i&1\end{pmatrix},
 \qquad V=\frac1{\sqrt5}\begin{pmatrix}-2\mathrm i&1\\1&-2\mathrm i\end{pmatrix}.
\]
Multiplication gives $BU=UB^*$ and $BV=VB^{\mathsf T}$ with symmetric
unitaries. In fact $U^2=V^2=(-3I-4\mathrm i F)/5$ with $F$ the
exchange matrix, and neither square commutes with $B$.
On $B\oplus B$, the coefficients $J_0\otimes U$ and
$J_0\otimes V$, with $J_0=\left(\begin{smallmatrix}0&1\\-1&0\end{smallmatrix}\right)$,
are skew-symmetric unitaries. Neither matrix admits a real orthogonal
witness for either equation. Indeed, write $I_r\otimes B=X+\mathrm iY$
for $r=1,2$. Then $Y=I_r\otimes\diag(1,-1)$, and $X=I_r\otimes E_{12}$
maps the minus eigenspace of $Y$ onto the plus eigenspace and vanishes
on the latter. A real conjugation witness preserves $\operatorname{ran}X$
by commutation with $X$, yet must interchange the two eigenspaces of $Y$.
A real transpose witness preserves both eigenspaces of $Y$, yet must
map $\operatorname{ran}X^{\mathsf T}$ onto $\operatorname{ran}X$. Both
are impossible. These examples are minimal for the respective signs.
In size one all transpose witnesses can be taken real, and conjugation
symmetry requires a real scalar. In size two every skew unitary is a
phase times $J_0$, and no skew unitary exists in odd size.
\end{proof}

\paragraph{Links between the branches.}
The three operations commute and the product of any two distinct ones
is the third. Each preserves similarity by real orthogonal matrices.
Consequently any two of the three real orthogonal conditions imply the
third, with possibly different witnesses,
\[
 \UO\cap\VO=\UO\cap\JO=\VO\cap\JO .
\]
For example $AO_1=O_1A^*$ and $AO_2=O_2A^{\mathsf T}$ imply
$A O_1O_2=O_1A^*O_2=O_1O_2 A^\dagger$ by conjugating the second
equation. The unitary analogue is \eqref{eq:UA-J-UET-intersection}.
When $A$ is real the transpose and adjoint rows coincide. When $A$ is
Hermitian the conjugation and transpose rows coincide. For $A\in\CSym$
the conjugation and adjoint rows coincide, so \eqref{eq:adjoint-both-signs}
gives
\[
 \CSym\cap\US=\CSym\cap\JS=\CSym\cap\PTO,\qquad
 \CSym\cap\Uskew=\CSym\cap\Jskew .
\]

\begin{example}[Two full codes with the same projection]
\label{ex:fullcode-At}
For the family in \cref{prop:real-antiunitary}, set
\[
 A_t=\begin{pmatrix}\mathrm i&t\\-1/t&-\mathrm i\end{pmatrix},
 \quad F=\begin{pmatrix}0&1\\1&0\end{pmatrix},
 \quad c=\frac{t+t^{-1}}2,\qquad t>0.
\]
The identity $A_t^2=-2I$ and zero trace give $s=0$. The real
conjugation witnesses are the nonzero real multiples of $X_t$
in that proof. They are invertible, none is involutory, and
an orthogonal choice exists exactly at $t=1$. Thus $e=1$.
Since $A_tF=FA_t^\dagger$ and $F$ is symmetric unitary, $j=3$.

For the two diamonds take
\[
 V=\frac{I+\mathrm i cF}{\sqrt{1+c^2}},\qquad U=VF .
\]
Both are symmetric unitary since $F=F^{\mathsf T}=F^{-1}$ is real.
The upper right entry of
$A_t(I+\mathrm i cF)-(I+\mathrm i cF)A_t^{\mathsf T}$ equals
$t+t^{-1}-2c=0$. The difference is skew-symmetric, so it vanishes.
Hence $A_tV=VA_t^{\mathsf T}$ and $A_tU=UA_t^*$, using
$A_t^{\mathsf T}F=FA_t^*$. Right multiplication by $F$ also
converts a real orthogonal witness for either equation into one
for the other. Thus both circles occur exactly at $t=1$.
Since $t\ne-1/t$, the matrix itself is never symmetric. We obtain
\[
 t=1:\quad \fullpos{013}{\bothdepth}{\bothdepth},
 \qquad
 t\ne1:\quad \fullpos{013}{\sqdepth}{\sqdepth}.
\]
These are the two positions in \eqref{eq:At-selection}.
In particular two frames on $u$ need not imply $e=3$, and two
frames on $v$ need not imply $A^{\mathsf T}=A$.
\end{example}

\subsection{Skew-symmetric witnesses in the three unitary branches}
\label{sec:skew-families}

For a unitary coefficient $S$ in \eqref{eq:witness-comparison}, the two transpose signs
$S^{\mathsf T}=\pm S$ are equivalent to $SS^*=\pm I$, respectively.
In particular $\Uskew$ admits a commuting antiunitary with square
$-I$, while $\Vskew$ uses an antiunitary with square $-I$ taking
$A$ to $A^\dagger$. For $\Jskew$ the linear orthogonal witness has
square $-I$ by \eqref{eq:adjoint-both-signs}. The sign belongs to the witness. For example, $I_{2m}$ admits both
$I_{2m}$ and $\mathfrak J_m=\left(\begin{smallmatrix}0&I_m\\-I_m&0\end{smallmatrix}\right)$
in all three equations. An invertible skew-symmetric coefficient requires
even size, since taking determinants gives $\det S=(-1)^n\det S$.

The real and quaternionic alternatives are treated in
\cite{SergeichukQuiver,IkramovReal,IkramovRecognition}, and the transpose decomposition in
\cite{GarciaTener}. We give a common proof for these two equations and a
real orthogonal reduction for the adjoint equation.
\begin{proposition}[Block forms and decomposition by sign]
\label{prop:skew-parent-sums}
In dimension $2m$ the three skew-symmetric classes have the following
forms, with $m\times m$ blocks. The first two rows allow unitary
similarity, and the third allows real orthogonal similarity.
\begin{equation}
\begin{array}{c@{\qquad}c@{\qquad}l}
\Uskew & \begin{pmatrix}B&C\\-C^*&B^*\end{pmatrix}
  & B,C\text{ arbitrary}\\[6pt]
\Vskew & \begin{pmatrix}B&C\\D&B^{\mathsf T}\end{pmatrix}
  & C^{\mathsf T}=-C,\quad D^{\mathsf T}=-D\\[6pt]
\Jskew & \begin{pmatrix}B&C\\D&B^\dagger\end{pmatrix}
  & C^\dagger=-C,\quad D^\dagger=-D .
\end{array}
\label{eq:three-skew-forms}
\end{equation}
Each parent consists precisely of the direct sums $A_+\oplus A_-$
up to the indicated similarity, with either summand allowed to be absent.
\begin{equation}
\begin{array}{c|cc|c}
\text{Parent}& A_+ & A_- & \text{Change of basis}\\ \hline
\UA & \US & \Uskew & \text{unitary}\\
\VT & \VS & \Vskew & \text{unitary}\\
\JO & \JS & \Jskew & \text{real orthogonal}
\end{array}
\label{eq:three-parent-sums}
\end{equation}
The adjoint parent here is $\JO$. Extending the last row to arbitrary
unitary changes of basis would give all of $\mathcal J$, since its
Hermitian involutory metric can be unitarily diagonalized.
\end{proposition}
\begin{proof}
For either of the first two equations put $\Theta=SK$. Then
$\Theta A\Theta^{-1}=A$ for conjugation and $\Theta A\Theta^{-1}=A^\dagger$
for transposition. In the latter case $\Theta$ also takes $A^\dagger$
back to $A$. If $\Theta^2=-I$, each unit vector $e$ is orthogonal to
$\Theta e$ by antiunitarity. Taking pairs $e,-\Theta e$ successively
in the invariant orthogonal complements and grouping the first vectors
together gives the coefficient $\mathfrak J_m$. For the adjoint equation,
\cref{prop:intertwiner-asymmetry} supplies a real skew orthogonal
coefficient. The same paired construction over $\R$ puts it in the
form $\mathfrak J_m$. Multiplying out $A\mathfrak J_m=\mathfrak J_m F$
with $F=A^*,A^{\mathsf T},A^\dagger$, respectively, gives exactly
\eqref{eq:three-skew-forms} in both directions.

For a general $\Theta$ in the first two rows, $\Theta^2$ is unitary
and commutes with $A$ and $A^\dagger$. Its eigenspaces $E_\lambda$
therefore reduce $A$, and $\Theta$ maps $E_\lambda$ onto $E_{\lambda^*}$.
Keep $\Theta$ on $E_{1}$ and $E_{-1}$. On each nonreal pair use
$\Theta$ from $E_\lambda$ to $E_{\lambda^*}$ and $\Theta^{-1}$ on
the return trip. Both maps implement the same action on $A$, so this
replacement gives an antiunitary involution on the pair. All such
pairs can thus be included in $A_+$.

For $AO=OA^\dagger$ with $O$ real orthogonal, $O^2$ commutes with $A$
and $O^{\mathsf T}$ also intertwines by \cref{prop:intertwiner-asymmetry}.
On $\ker(I+O^2)$ keep $O$, which is skew there. On its orthogonal
complement the matrix $L=O+O^{\mathsf T}$ is invertible and symmetric. Since
$L^2=2I+O^2+O^{-2}$ commutes with $A$ and $A^\dagger$,
$L(L^2)^{-1/2}$ is a symmetric orthogonal adjoint witness there.
Both subspaces have real orthonormal bases. Conversely, in each row
take the direct sum of the two coefficients and undo the indicated
change of basis.
\end{proof}

\paragraph{What changes under unitary similarity?}
Let $\operatorname{Orb}_u(\mathcal X)=
\{LAL^\dagger:A\in\mathcal X,\ L\in U(n)\}$.
The fixed-coordinate restrictions have the following unitary orbits,
\[
 \operatorname{Orb}_u(\UO)=\UA,\qquad
 \operatorname{Orb}_u(\VO)=\VT,\qquad
 \operatorname{Orb}_u(\JS)=\operatorname{Orb}_u(\JO)=\mathcal J.
\]
Indeed, for each of the first two rows choose orthonormal bases in
which the two antiunitary coefficients are $I$ and $\mathfrak J_m$.
Their direct sum is real orthogonal. In the adjoint row, diagonalize
the Hermitian involution of \cref{prop:unitary-adjoint-J}. The reverse
inclusions follow from unitary invariance of the three upper classes.
In contrast, $\operatorname{Orb}_u(\CSym)=\VS$ by the factorization
$V=LL^{\mathsf T}$ above.

We combine this decomposition with \cref{prop:UA-position}
and \cite[Corollary~2.3]{GarciaTener}, then prove sharpness by
explicit examples.
\begin{proposition}[First dimensions requiring both signs]
\label{prop:skew-union-thresholds}
For each fixed positive dimension $n$,
\begin{equation}
\begin{aligned}
\UA&=\US\cup\Uskew &&\Longleftrightarrow\quad n\leq4,\\
\VT&=\VS\cup\Vskew &&\Longleftrightarrow\quad n\leq8,\\
\JO&=\JS\cup\Jskew &&\Longleftrightarrow\quad n\leq2.
\end{aligned}
\label{eq:three-sign-thresholds}
\end{equation}
\end{proposition}
\begin{proof}
\emph{Lower bounds.}
The least possible size of a skew block without a symmetric witness
is at least $4,8,2$, respectively. Indeed $\UA=\US$ through size three
by \cref{prop:UA-position}, $\VT=\VS$ through size seven by
\cite[Corollary~2.3]{GarciaTener}, and a skew block has even size.
One can also see the transpose equality directly from
\eqref{eq:three-parent-sums}. In total size at most seven the
skew summand, if present, has even size at most six, so it lies
in $\VS$ by \cref{lem:small-skew-hamiltonian}. Direct sums and
unitary similarity preserve $\VS$. Hence the whole matrix lies
in $\VS$.
At or below each bound a decomposition with two nonempty summands
therefore admits a symmetric witness on both. It remains to attain
the three bounds and force an additional symmetric summand.

\emph{Conjugation.} Recall \eqref{eq:UA-minus-without-plus}. With
$Z=\diag(1,-1)$ and $J_0=\left(\begin{smallmatrix}0&1\\-1&0\end{smallmatrix}\right)$,
\[
 L_4=\wmat{013O|B}=\begin{pmatrix}I_2+\mathrm i Z&I_2\\-I_2&2I_2+J_0\end{pmatrix},
 \qquad L_4(I_2\otimes J_0)=(I_2\otimes J_0)L_4^* .
\]
Any unitary witness also intertwines the Hermitian parts, both
$\diag(I_2,2I_2)$, so it is block diagonal. The off-diagonal $I_2$
makes its two blocks equal. Their common value commutes with $J_0$
and anticommutes with $Z$, hence is a phase times $J_0$.

\emph{Transposition.} Use the real matrix $L_8=X+Y$ with the same
blocks as in \eqref{eq:ER-H-eight-blocks}. Take
$X=\diag(I_2,2I_2,3I_2,4I_2)$ and $Y^{\mathsf T}=-Y$ with zero diagonal
blocks. Every upper block is $Z$ except
$Y_{34}=\left(\begin{smallmatrix}0&1\\1&0\end{smallmatrix}\right)$.
Then $I_4\otimes J_0$ commutes with $X$ and anticommutes with $Y$.
Any unitary transpose witness $S$ satisfies both $L_8S=SL_8^{\mathsf T}$
and $L_8^{\mathsf T}S=SL_8$, the latter by unitarity and reality of $L_8$.
Thus $S=\diag(S_1,S_2,S_3,S_4)$ and $S_j=-ZS_iZ$ on every $Z$ edge.
Edges $12,13,14$ give $S_2=S_3=S_4$, and edge $23$ then gives
$S_1=S_2$ and anticommutation with $Z$. Edge $34$ forces the common
block to anticommute also with $Y_{34}$, leaving only a phase times $J_0$.

\emph{Adjoint.} Put $L_2=\mathrm i Y$ with
$Y=\left(\begin{smallmatrix}0&2\\-1&0\end{smallmatrix}\right)$.
Then $L_2J_0=J_0L_2^\dagger$. A symmetric unitary witness $S$ would
make $YS=-SY^{\mathsf T}$ skew-symmetric. Its singular values would
be equal, whereas those of $YS$ are $2,1$.

\emph{Sharpness in every larger size.}
To each $L_d$ append $n-d\geq1$ distinct real scalars outside its
spectrum. The displayed skew coefficient extended by the identity
still gives a parent witness, even in $\UO,\VO,\JO$, respectively.
Disjoint spectra force every intertwiner to respect the original block
and each singleton. The original block excludes a symmetric coefficient
and a singleton excludes a skew one. Thus neither sign suffices globally.
\end{proof}

\paragraph{Reading the two diamonds.}
The separating blocks also give the reverse noncontainments needed
in \cref{fig:hierarchy}. The matrix $L_4$ belongs to
$\UO\cap\Uskew$ outside $\US$, and $L_8$ belongs to
$\VO\cap\Vskew$ outside $\VS$. Their real orthogonal witnesses extend by
the identity on disjoint real scalars. Conversely the two-dimensional
$B$ of \cref{prop:intertwiner-asymmetry} belongs to $\US\cap\VS$
outside $\UO\cup\VO$, and the same extension applies. Thus
\[
\begin{array}{c|cc}
 &\text{proper inclusion}&\text{incomparable classes}\\\hline
 \US,\UO & \UO\subsetneq\US\ (2\le n\le3)&n\ge4\\
 \VS,\VO & \VO\subsetneq\VS\ (2\le n\le7)&n\ge8
\end{array}
\]
For $n=1$ the two classes in each row agree.
\Cref{sec:diamond-intersections} determines whether the arms cover
their parent and how their overlap compares with the lower class.
The additional requirement of a real parity in that overlap is
analyzed in \cref{prop:hierarchy-PT-US-gap}.

\paragraph{The two adjoint signs.}
In the adjoint row
$\JS$ and $\Jskew$ are both contained in $\JO$. They can overlap,
as $I_{2m}$ shows, and neither contains the other in even dimension.
For one direction extend $L_2$ by blocks $\lambda I_2$ with
$\lambda\in\R\setminus\spec L_2$ and take $J_0$ on each added block.
Spectral separation preserves the obstruction on $L_2$. For the other take a simple real diagonal matrix, whose
commuting matrices are diagonal. Finally $\mathrm i I_{2m}$ belongs
to $\Vskew$ outside $\CC$, whereas $\Uskew,\Jskew\subseteq\GG$.

\subsection{A common rank test for five witness classes}
\label{sec:matched-tests}
The five classes $\JS,\UO,\VT,\VS,\VO$ differ in the target matrix
and in which entries of the witness are independent. They can all be
decided by solving linear equations and finding a matrix of maximum
rank in the solution space. We first explain why this works, then give
a deterministic rank calculation and trace alternatives for the three
classes without a symmetry constraint on the witness.

\subsubsection{The two equations to solve}
For the chosen target $B$ solve the \emph{pair} of equations
\begin{equation}
 AZ=ZB,\qquad A^\dagger Z=ZB^\dagger .
 \label{eq:matched-linear}
\end{equation}
With the column vectorization of \cref{sec:antilinear-tests}, the system is
\begin{equation}
 \mathcal D_{A,B}\vect Z=0,\qquad
 \mathcal D_{A,B}=
 \begin{pmatrix}
 I\otimes A-B^{\mathsf T}\otimes I\\
 I\otimes A^\dagger-B^*\otimes I
 \end{pmatrix}.
 \label{eq:matched-vec}
\end{equation}
Use the field and symmetry constraint in \cref{tab:matched-tests}.
For a real unknown, stack the real and imaginary parts of
$\mathcal D_{A,B}$ into one real system. For a symmetric unknown,
identify $z_{ji}$ with $z_{ij}$ for $i<j$. A nullspace basis, reshaped
into matrices, gives a basis of $\mathcal L$. The dimension of this
nullspace counts independent solutions. The rank tested below is
the rank of a solution matrix, which is a different quantity.

\begin{table}[htbp]
\centering\small
\begin{tabular}{@{}lcccl@{}}
\toprule
Class & $B$ & $B^\dagger$ & Entries of $Z$ & Additional equation\\
\midrule
$\JS$ & $A^\dagger$ & $A$ & real & $Z^{\mathsf T}=Z$\\
$\UO$ & $A^*$ & $A^{\mathsf T}$ & real & none\\
$\VT$ & $A^{\mathsf T}$ & $A^*$ & complex & none\\
$\VS$ & $A^{\mathsf T}$ & $A^*$ & complex & $Z^{\mathsf T}=Z$\\
$\VO$ & $A^{\mathsf T}$ & $A^*$ & real & none\\
\bottomrule
\end{tabular}
\caption{Each row specifies a linear solution space $\mathcal L$ in
\eqref{eq:matched-linear}. Membership means that its maximum rank is $n$.
For the three transpose rows the same two coefficient matrices can be reused.}
\label{tab:matched-tests}
\end{table}

We use the polar argument for matched adjoints
\cite[Sec.~3]{IkramovRecognition} and check its compatibility
with the real and symmetric restrictions. For $\JS$ we also use
\cref{lem:adjoint-real-sign}.
\begin{theorem}[Invertibility in the matched solution space]
\label{thm:matched-polar}
Fix a row of \cref{tab:matched-tests}, let $\mathbb F$ be its field
and let $Z_1,\ldots,Z_d$ be an $\mathbb F$-basis of its solution space
$\mathcal L$. For every $A\in M_n(\C)$ the following conditions are
equivalent.
\begin{equation}
 \boxed{\begin{aligned}
 A\text{ belongs to the indicated class}
 &\iff \max_{Z\in\mathcal L}\rank Z=n\\
 &\iff \det\!\left(\sum_{j=1}^d t_j Z_j\right)
       \not\equiv0\quad\text{in }\mathbb F[t_1,\ldots,t_d].
 \end{aligned}}
 \label{eq:matched-rank}
\end{equation}
From any invertible solution one obtains the required witness
$Q=Z(Z^\dagger Z)^{-1/2}$. This last step is optional for membership.
\end{theorem}
\begin{proof}
A unitary witness satisfies $A=QBQ^\dagger$ and hence
$A^\dagger=QB^\dagger Q^\dagger$. For $\JS$ take the equivalent
real symmetric orthogonal witness of \eqref{eq:adjoint-both-signs}.
This proves necessity in all five rows.

Conversely, let $Z\in\mathcal L$ be invertible. The adjoint of the
second equation gives $Z^\dagger A=BZ^\dagger$, so
\[
 (Z^\dagger Z)B=Z^\dagger AZ=B(Z^\dagger Z).
\]
Taking adjoints proves commutation with $B^\dagger$ as well. Hence
$H=(Z^\dagger Z)^{1/2}$ and $H^{-1}$ commute with both targets.
The polar factor $Q=ZH^{-1}$ is unitary and satisfies $AQ=QB$.
If $Z$ is real, $H$ and $Q$ are real.

To check symmetry, transpose the right polar decomposition $Z=QH$.
Then $Z^{\mathsf T}=H^{\mathsf T}Q^{\mathsf T}$ is a left polar
decomposition since $H^{\mathsf T}>0$. Left and right decompositions
of an invertible matrix have the same unique unitary factor. Thus
$Z^{\mathsf T}=Z$ gives $Q^{\mathsf T}=Q$. For $\JS$ this makes
$Q$ a real orthogonal involution. For $\VS$ it makes $Q$ a
symmetric unitary, with no requirement that $Q^2=I$.

Finally $\R$ and $\C$ are infinite fields, so the determinant polynomial
is nonzero precisely when some linear combination is invertible.
The zero solution space fails this test for $n\ge1$. Testing the
basis elements separately is insufficient. For example, the span of
$E_{11},E_{22}$ contains $I_2$ although both basis matrices are singular.
\end{proof}

\paragraph{Relation to the earlier classes.}
Taking $B=A^\dagger$ with unrestricted complex or real entries gives
$\mathcal J$ or $\JO$, respectively. For $B=A^*$ unrestricted complex
entries give $\UA$. If one additionally takes $Z^{\mathsf T}=Z$,
the complex and real versions give $\US$ and $\PTO$, respectively.
In these last two cases transposing $AZ=ZA^*$ already gives
$A^\dagger Z=ZA^{\mathsf T}$. This simplification is specific to the
conjugation target. In general the second equation is essential.

\begin{example}[What a single intertwining equation misses]
\label{ex:missing-adjoint}
Consider the weighted shift in \cite[Eq.~(1.1)]{GarciaTener}, also used
in \eqref{eq:junction-minimal-Z3},
\[
 N=\wmat{130B|-}=\begin{pmatrix}0&1&0\\0&0&2\\0&0&0\end{pmatrix},
 \qquad Z=\begin{pmatrix}0&0&1\\0&2&0\\1&0&0\end{pmatrix}.
\]
Then $NZ=ZN^{\mathsf T}=ZN^\dagger$ with $Z$ real symmetric and
invertible. A unitary $Q$ with $NQ=QN^{\mathsf T}$ would send
$\ker N^{\mathsf T}$ onto $\ker N$ and $\ker((N^{\mathsf T})^2)$
onto $\ker N^2$. These flags force $Qe_2$ to be a phase times $e_2$.
But $\|NQe_2\|=1$ while $\|QN^{\mathsf T}e_2\|=2$.
Thus even an invertible real symmetric solution of the first equation
can give a false positive for all three transpose rows and for $\JS$.
For $\UO$ the analogous failure occurs at $t=2$ in
\cref{prop:real-antiunitary}, where the first real equation alone tests $\EE$.
\end{example}

\subsubsection{Finding the maximum rank without expanding a determinant}
\label{sec:matched-rank-algorithm}
To decide whether a singular trial matrix can be improved, inspect
what the other solutions do to its kernel. The stopping rule below depends on the
two equations in \eqref{eq:matched-linear}.

The improving minor is the argument of \cite[Lemma~2.2]{IvanyosKarpinskiSaxena}. For the greedy method on homomorphism spaces see \cite[preprint, Secs.~6.3--6.3.1]{IvanyosWong}. The proof here verifies the stopping rule also for our symmetric and real restrictions by closure under $Z(T^\dagger Z)^k$.
\begin{proposition}[Deterministic rank increase]\label{prop:matched-ascent}
In each space $\mathcal L$ of \cref{tab:matched-tests}, begin with
$T=0$. At a current $T$ of rank $r<n$, put $K_0=\ker T$ and
$R_0=\operatorname{im}T$, over the field of the row.
With basis matrices $P$ for $\ker T$ and $Q$ for $\ker T^\dagger$
(columns spanning the indicated spaces), the test
$Z_j K_0\not\subseteq R_0$ is simply $Q^\dagger Z_jP\ne0$.
\begin{enumerate}[label=(\roman*)]
\item If a basis element $Z_j$ satisfies $Z_j K_0\not\subseteq R_0$,
choose $t$ from $1,\ldots,r+1$ for which $\rank(T+t Z_j)>r$.
Replace $T$ by this matrix and repeat.
\item If every basis element sends $K_0$ into $R_0$, then $T$ has
maximum rank in $\mathcal L$. Stop and reject membership.
\end{enumerate}
Reaching rank $n$ certifies membership. There are at most $n$ successful
updates, and the rule also applies to the earlier classes just described.
The direction alone can have rank $r$. The proof below requires
$r+1$ distinct nonzero trial scalars.
\end{proposition}
\begin{proof}
\emph{Existence of an improving step.}
In bases reducing $T$ by row and column operations to
$\diag(I_r,0)$, the lower right block of $Z_j$ is nonzero exactly
when $Z_j K_0\not\subseteq R_0$. Choose a nonzero entry there and the
minor of order $r+1$ using its row and column together with the first
$r$ rows and columns. The coefficient of $t$ in that minor of
$T+tZ_j$ is the chosen entry. The minor is a nonzero polynomial of
degree at most $r+1$ with a root at zero. It cannot vanish at all of
$1,\ldots,r+1$.

\emph{Why stopping certifies maximality.}
Assume $\mathcal L K_0\subseteq R_0$, meaning that every member has
this property. Fix any $Z\in\mathcal L$ and set $D=T^\dagger Z$.
The paired equations for $T$ and $Z$ imply
\[
 DB=T^\dagger AZ=BD,\qquad
 DB^\dagger=T^\dagger A^\dagger Z=B^\dagger D.
\]
Hence $ZD^k=Z(T^\dagger Z)^k$ satisfies both equations for all
$k\ge0$. Reality is preserved when required. In a symmetric row
both $Z$ and $T^\dagger$ are symmetric, and reversing this alternating
product leaves it unchanged. Thus $ZD^k\in\mathcal L$ in every row.

Let $E=\sum_{k\ge0}D^k K_0$. This finite-dimensional subspace is
$D$-invariant and contains $K_0$. The stopping condition applied to
each $ZD^k$ gives $ZE\subseteq R_0$. Since $T^\dagger$ is injective
on $R_0$, and $DE\subseteq E\cap\operatorname{im}T^\dagger
=E\cap K_0^\perp$, we obtain
\[
 \dim ZE=\dim DE\leq\dim E-\dim K_0 .
\]
Rank--nullity on $E$ gives $\dim\ker Z\geq\dim(E\cap\ker Z)
\geq\dim K_0$. Thus $\rank Z\leq\rank T$ for every competitor.
The argument does not extend automatically to a linear space defined
by the first equation alone.
\end{proof}

\begin{example}[Computing the symmetric and real restrictions]
For $L_2=\mathrm i\left(\begin{smallmatrix}0&2\\-1&0\end{smallmatrix}\right)$
in \cref{prop:skew-union-thresholds}, write
$Z=\left(\begin{smallmatrix}p&q\\q&r\end{smallmatrix}\right)$ real.
The first $\JS$ equation gives $q=0$, $p=2r$. The second gives
$q=0$, $r=2p$. The maximum rank is zero, despite $L_2\in\JO$.

For the matrix $B$ in the proof of \cref{prop:intertwiner-asymmetry},
denote the input here by $A=\left(\begin{smallmatrix}\mathrm i&1\\0&-\mathrm i\end{smallmatrix}\right)$.
For $Z=\left(\begin{smallmatrix}p&q\\r&s\end{smallmatrix}\right)$
over $\C$, the first transpose equation gives $r=q$ and $s=-2\mathrm i q$.
The second adds $p=-2\mathrm i q$. Hence
\[
 \mathcal L=\C\begin{pmatrix}-2\mathrm i&1\\1&-2\mathrm i\end{pmatrix}.
\]
The generator has determinant $-5$ and is symmetric, certifying
$\VT$ and $\VS$. Its unitary polar factor is the generator divided by
$\sqrt5$. The space contains no nonzero real matrix, excluding $\VO$.

Now apply the $\VO$ test to $A\oplus[0]$. Since $A$ is invertible,
the first equation forces both off-diagonal blocks of $Z$ to vanish.
The two equations on the leading block have just been shown to admit
only zero over $\R$. Thus $\mathcal L=\R E_{33}$. The first update
takes $T=0$ to $E_{33}$, of rank one. Every solution kills
$\ker T=\Span\{e_1,e_2\}$, so the stopping rule proves that no rank-three
solution exists. Over $\C$, the symmetric generator above extended by
$[1]$ certifies both transpose memberships $\VT$ and $\VS$.
\end{example}

\subsubsection{Odd words and reversed words}
\label{sec:orbit-words}
The general cutoff and the paired-word span proof appear in \cite[Theorems~3.1--3.2]{GroheRattanSeppelt}, crediting Pearcy. The three tests below specialize the matched tuples \cite{Pearcy,Procesi}.
\begin{proposition}[Finite trace tests for three orbit conditions]
\label{prop:new-word-tests}
Write $\mathbf X=(X,X^{\mathsf T},Y,Y^{\mathsf T})$ as in
\eqref{eq:real-imag} and $\mathbf A=(A,A^\dagger)$. Write
$w^{\mathrm{rev}}$ for the word with its letters in reverse order,
without changing the letters. Let $\nu(w)$ count the occurrences of
$Y$ and $Y^{\mathsf T}$ together. Each line below requires its identity
for every word in the indicated alphabet of length at most $2n^2-1$.
\begin{align}
 A\in\UO&\iff
  \tr w(\mathbf X)=0\quad\text{whenever $\nu(w)$ is odd},
  \label{eq:UO-trace}\\
 A\in\VT&\iff
  \tr w(\mathbf A)=\tr w^{\mathrm{rev}}(\mathbf A),
  \label{eq:VT-trace}\\
 A\in\VO&\iff
  \tr w(\mathbf X)=\tr w^{\mathrm{rev}}(\mathbf X).
  \label{eq:VO-trace}
\end{align}
The same length bound suffices for the two adjoint tests
\eqref{eq:search-J-trace}--\eqref{eq:search-JO-trace} and
the antiunitary test \eqref{eq:UA-trace}.
For the three two-letter comparisons
\eqref{eq:search-J-trace}, \eqref{eq:UA-trace} and
\eqref{eq:VT-trace}, \cref{thm:specht-exact,cor:specht-simple}
reduce the sufficient length to $3n-3$ when $3\leq n\leq7$ or,
for any $n\geq3$, when the real span of the two Hermitian parts
contains a matrix with simple spectrum. The reversal test
\eqref{eq:VT-trace} attains this length. For every $n\geq2$
the three two-letter tests also admit the unrestricted cutoff
\eqref{eq:specht-log} with $d=n$.
\end{proposition}
\begin{proof}
\emph{First compare all words.}
Unitary similarity is characterized by equal traces with the adjoint
letters matched. Simultaneous real orthogonal similarity uses the
corresponding matched transpose letters, as in
\cref{sec:adjoint-trace-tests}. For $\UO$, a single orthogonal matrix
carries $(X,Y)$ to $(X,-Y)$. The target tuple including transposes is
$(X,X^{\mathsf T},-Y,-Y^{\mathsf T})$. Its word traces acquire exactly
the factor $(-1)^{\nu(w)}$, proving the odd-word rule.

For $\VT$ the target pair is $(A^{\mathsf T},A^*)$, the list
of transposes of $(A,A^\dagger)$. For $\VO$ the target real
tuple is $(X^{\mathsf T},X,Y^{\mathsf T},Y)$, again obtained by
transposing each source letter. For any list $\mathbf C=(C_1,\ldots,C_m)$,
\[
 w(C_1^{\mathsf T},\ldots,C_m^{\mathsf T})
     =\bigl(w^{\mathrm{rev}}(\mathbf C)\bigr)^{\mathsf T}.
\]
Taking traces gives the two reversal tests. Reversal does not take a
complex conjugate.

\emph{Bound the length.}
For the matched source and target lists $\mathbf C,\mathbf D$ define
\[
 \mathcal W_k=\Span\{(w(\mathbf C),w(\mathbf D)):|w|\leq k\}
 \ \subseteq M_n(\mathbb F)\oplus M_n(\mathbb F),
\]
over $\mathbb F=\C$ or $\R$ as appropriate. The empty word gives
$\mathcal W_0=\Span\{(I,I)\}$. If $\mathcal W_{k+1}=\mathcal W_k$,
right multiplication by each pair $(C_j,D_j)$ preserves this space,
so all later spans are equal. Starting at dimension one, there can be
at most $2n^2-1$ strict increases. Thus $\mathcal W_{2n^2-1}$ contains
all pairs of word values. The functional $(P,Q)\mapsto\tr P-\tr Q$
vanishes on this space exactly when the required traces agree.
For $\mathcal J$ and $\UA$, compare $(A,A^\dagger)$ respectively
with $(A^\dagger,A)$ and $(A^*,A^{\mathsf T})$. For $\JO$ use
the two tuples in \eqref{eq:search-JO-trace}. The same argument
applies unchanged. The sharper two-letter bounds follow by
applying the Specht comparisons to the indicated pairs and, in
\eqref{eq:VT-trace}, to $A$ and $A^{\mathsf T}$.
\end{proof}

One can avoid listing the words. Start with $(I,I)$, extend each
retained pair once by every matched letter on the right, and keep
only linearly independent pairs. At termination the span is invariant
and contains the empty word. Testing the trace difference on the
retained basis therefore suffices.

\begin{example}[Two short obstructions]\label{ex:short-orbit-words}
For $A_t=X_t+\mathrm i Z$ in \cref{prop:real-antiunitary}, every
ordinary odd word in $X_t,Z$ has zero trace by real similarity.
The enlarged alphabet detects
\[
 \tr(X_t X_t^{\mathsf T} Z)=t^2-t^{-2}.
\]
This excludes $t\ne1$ for $t>0$. The linear test gives the same result.
The first real equation leaves $Z'=bX_t$ for the unknown witness $Z'$.
The second requires $[X_t^{\mathsf T},Z']=0$, hence
$b(t^2-t^{-2})=0$. At $t=1$, $X_1$ itself supplies the orthogonal
coefficient, although no real involutory parity exists.
Thus the odd-word rule here tests $\UO$ and must be distinguished from
the parity test under the simple-spectrum hypothesis of \cref{thm:finite-odd}.

For the real shift $N=\wmat{130B|-}$ of \cref{ex:missing-adjoint},
take $w=x^2y^2xy$ at $(x,y)=(N,N^{\mathsf T})$. Since
$N^2(N^{\mathsf T})^2=4E_{11}$ and $(N^{\mathsf T})^2N^2=4E_{33}$,
the two traces are $4$ and $16$, respectively, using
$NN^{\mathsf T}=\diag(1,4,0)$ and $N^{\mathsf T}N=\diag(0,1,4)$.
This single reversed pair excludes both $\VT$ and $\VO$.
The full code is $\fullpos{130}{\bothdepth}{\varnothing}$.
Indeed, $N$ is nilpotent with $N^2\ne0$, so the block at zero
has length three and $N\in\RR\setminus\Nzero$. Since $N$ is
real, the identity gives orthogonal parity and both antiunitary
memberships. Also $N^\dagger=N^{\mathsf T}$, so failure of
$\VT$ excludes $\mathcal J$.
\end{example}

The unrestricted word tests do not impose a transpose sign on the
witness. For example, the separating blocks $L_2$ and $L_8$ in
\cref{prop:skew-union-thresholds} pass the $\JO$ and $\VT$ tests,
respectively, but fail $\JS$ and $\VS$. The symmetric subspaces in
\cref{tab:matched-tests} impose the missing condition.

\subsection{The bridge between fixed parity and a fixed metric}
Let $\mathcal P=\mathcal P^{\mathsf{T}}\in M_n(\R)$ and $\mathcal P^2=I$.
For $A\in\CSym$,
\begin{equation}
 A\mathcal P=\mathcal P A^{*}
 \quad\Longleftrightarrow\quad
 A\mathcal P=\mathcal P A^\dagger
 \quad\Longleftrightarrow\quad
 A^\dagger\mathcal P=\mathcal P A.
\end{equation}
The same $\mathcal P$ therefore implements PT symmetry and
selfadjointness in an involutory Hermitian metric. This explains the
coincidence in restricted symmetric models. For a Hermitian or
complex-symmetric matrix, a real involutory parity can always be
replaced by an orthogonal one, as the following lemma proves.
This replacement is not asserted for a general complex matrix.

\begin{lemma}[Polar normalization of a real parity]
\label{lem:polar-parity}
Let $A\in\HH\cup\CSym$ and let $S$ be a real involution with
$AS=SA^{*}$. Then the orthogonal polar factor $U$ of $S$ is a real
symmetric orthogonal involution of the same signature with
$AU=UA^{*}$. If $A\in\CSym$, then also $AU=UA^\dagger$.
\end{lemma}
\begin{proof}
For either $A\in\HH$ or $A\in\CSym$, its entrywise parts satisfy
$X^{\mathsf{T}}=X$ and $Y^{\mathsf{T}}=\pm Y$, and $AS=SA^{*}$ means that
$S$ commutes with $X$ and anticommutes with $Y$. Transposition shows
that $S^{\mathsf{T}}$ has the same properties. Thus $S^{\mathsf{T}}S$
commutes with $X,Y$. Its positive square root $R$ does too, and the
orthogonal polar factor $U=SR^{-1}$ has the required intertwining
relations. The polar factor of $S^{-1}$ is $U^{\mathsf{T}}$; since
$S^{-1}=S$, uniqueness gives $U=U^{\mathsf{T}}$, hence $U^2=I$.
Writing $S=UR$ gives $URU=R^{-1}$, so $UR^t$, $0\leq t\leq1$, is a
continuous path of involutions from $U$ to $S$. Its integer
eigenvalue multiplicities cannot change, so $U$ and $S$ have the same
signature. For complex-symmetric $A$, $A^\dagger=A^{*}$, so this
orthogonal parity is also an adjoint intertwiner.
\end{proof}
Up to the construction of the orthogonal factor, this proof needs
only invertibility of the real witness $S$. Thus
\[
 \HH\cap\EE=\HH\cap\UO,\qquad
 \CSym\cap\EE=\CSym\cap\UO=\CSym\cap\JO .
\]
For the last equality use $A^*=A^\dagger$ on $\CSym$. With the
additional condition $S^2=I$ we obtain
\begin{equation}
 \CSym\cap\PP=\CSym\cap\PTO=\CSym\cap\JS\subseteq\JO,
 \qquad \HH\cap\PP=\HH\cap\PTO.
 \label{eq:symmetric-PT-orthogonal}
\end{equation}
The dimension-dependent equalities, strict inclusions and counterexamples
are treated together in \cref{sec:all-intersections}.

\subsection{Fixed parity and eigenvalue collisions in two and three dimensions}
The family $A_\gamma$ of \eqref{eq:gamma-model} is complex-symmetric, so the bridge above applies to its exchange parity. For
every $\gamma$ it therefore lies in
$\CSym\cap\PTO\cap\JS$, with $M=\mathcal P$ as its adjoint metric. Its square-root collision at $|\gamma|=1$ shows how a
complex-symmetric PT model passes from a real diagonalizable
spectrum through an exceptional point to a nonreal conjugate pair.
A fixed parity can constrain a collision further when one also
imposes complex symmetry. For example, take $A=\diag(0,0,3)$
and $\mathcal P=\diag(1,1,-1)$. The unperturbed double eigenspace is
positive for the form $\mathcal P$. For every sufficiently small
complex-symmetric perturbation preserving this parity, the spectral
subspace near zero remains positive by continuity of its Riesz
projection. The bridge above makes the restriction self-adjoint
for this positive form, so both eigenvalues stay real. Without
the symmetry of the transpose, the real skew perturbation
$t(E_{12}-E_{21})$ preserves the same parity and gives
$\pm\mathrm i t$ for every nonzero real $t$.

\subsection{Five related families}\label{sec:other-related-families}

Two familiar symmetries prescribe the intertwining matrix in advance.
Total nonnegativity imposes inequalities on the entries and minors.
The last two families are related to the hierarchy by a change of spectral variable.

\paragraph{Centrohermitian and perhermitian matrices.}
Let $F e_j=e_{n+1-j}$ be coordinate reversal. Since $F$ is a real symmetric
involution, the two conditions give the inclusions
\[
\begin{aligned}
  AF=FA^* &\quad\text{(centrohermitian)} &&\Longrightarrow A\in\PTO,\\
  AF=FA^\dagger &\quad\text{(perhermitian)} &&\Longrightarrow A\in\JS\subseteq\JO .
\end{aligned}
\]
See Lee~\cite{LeeCentro} and Pressman~\cite{Pressman}.
Both conditions hold precisely when either one holds and $A\in\CSym$,
since cancellation of $F$ gives $A^*=A^\dagger$.
For example, $\left(\begin{smallmatrix}0&\mathrm i\\-\mathrm i&0\end{smallmatrix}\right)$
is only centrohermitian, $E_{12}$ in size two is only perhermitian, and
$\operatorname{diag}(1,2)\in\HH\cap\PTO$ satisfies neither reversal equation.

\paragraph{Totally nonnegative matrices.}
A real matrix is \emph{totally nonnegative} if every minor is nonnegative.
It belongs to $\RR\cap\PTO$ and its eigenvalues are nonnegative.
The parity is $I$. To see the spectral assertion, let $r=\operatorname{rank}A$
and set $F_t=(t^{(i-j)^2})_{i,j=1}^n$ for $0<t<1$.
Every minor of $F_t$ is positive for sufficiently small $t$.
Indeed, in each determinant the order-preserving matching uniquely minimizes
the sum of squared index differences, so the leading coefficient is $+1$.
Undoing an inversion
in the matched columns decreases that sum by twice the product of the two
positive index gaps.
For $1\le k\le r$, some minor of $A$ of order $k$ is positive.
Cauchy--Binet therefore makes every minor of $F_t A F_t$ of order $k$ positive.
Its $k$th compound has a simple positive dominant eigenvalue by Perron--Frobenius.
The compound eigenvalues are the $k$-fold products of eigenvalues with distinct
indices. Thus, in decreasing order of modulus, each initial product
$\lambda_1\cdots\lambda_k$ is positive for $k\le r$.
Taking ratios gives $r$ positive eigenvalues, and rank forces any others to vanish.
Now $F_t\to I$ as $t\downarrow0$, so continuity gives the assertion for $A$.
The totally nonnegative matrix $J_2(1)$ lies outside $\Nzero$ and hence
outside $\QQ$ and $\QD$. For the Jordan structure in the irreducible case
see Fallat and Gekhtman~\cite{FallatGekhtman}.

\paragraph{Anti-PT symmetry.}
With the same real involutory parity $\mathcal P$ as in $\PP$,
\[
 A\mathcal P=-\mathcal P A^*
 \quad\Longleftrightarrow\quad
 (-\mathrm i A)\mathcal P=\mathcal P(-\mathrm i A)^* .
\]
Thus the family is $\mathrm i\,\PP$ and its spectrum is invariant under
$\lambda\mapsto-\lambda^*$. For example, swapping the coordinates pairs
$1+\mathrm i$ and $-1+\mathrm i$ on the diagonal.
Peng et al.~\cite{PengAntiPT} realize this symmetry in atomic optics.

\paragraph{Pseudo-unitary matrices.}
For an invertible Hermitian metric $\eta$, pseudo-unitarity means
$V^\dagger\eta V=\eta$~\cite{MostafPseudoUnitary}.\footnote{In finite dimension the same metric works for a
logarithm. Choose local logarithm branches on the spectrum so that
$\ell(1/z^*)=-\ell(z)^*$. Choose them in pairs off the unit circle
and take purely imaginary logarithm values on it. The identity
extends locally by uniqueness of the branch with that value.
Functional calculus applied to $\eta^{-1}V^\dagger\eta=V^{-1}$
gives $\eta^{-1}\ell(V)^\dagger\eta=-\ell(V)$, so
$V=\exp(\mathrm i H)$ with $H=-\mathrm i\,\ell(V)$
self-adjoint for $\eta$.}
Then $V^{-1}=\eta^{-1}V^\dagger\eta$, so eigenvalues pair under
$\lambda\mapsto1/\lambda^*$. The Cayley transform relates this family to $\GG$.
For $-\mathrm i\notin\spec(A)$, put $V=(A-\mathrm i I)(A+\mathrm i I)^{-1}$.
Direct expansion gives
\[
 (A+\mathrm i I)^\dagger(V^\dagger\eta V-\eta)(A+\mathrm i I)
 =2\mathrm i(\eta A-A^\dagger\eta).
\]
Hence the same metric works in both equations. The inverse is
$A=\mathrm i(I+V)(I-V)^{-1}$ when $1\notin\spec(V)$.
For example, $\operatorname{diag}(2,1/2)$ is pseudo-unitary with metric $F$.
Both the anti-PT and pseudo-unitary families contain $\mathrm i I\notin\GG$.

\section{Maximal real dimensions and parameter redundancies}
\label{sec:parameters}
We count the real parameters of the matrix $A$ in fixed coordinates
for all twenty-one classes in \cref{fig:hierarchy}. Throughout,
$\dim_{\R}$ means maximal real semialgebraic dimension. A class may
have pieces of smaller dimension and need not be a manifold.

The distinction between a matrix and a matrix with a chosen witness
is essential. Suppose the witnesses of one type form an orbit of
dimension $d$ and the matrices for each fixed witness form a space
of dimension $f$. The pairs have dimension $d+f$. Let $X_j$
consist of the matrices for which the family of witnesses of this
type has real dimension $j$. The semialgebraic fiber dimension
theorem, a consequence of Hardt's triviality theorem
\cite{CosteSAG}, gives
\[
 d+f=\max_{X_j\ne\varnothing}(\dim_{\R}X_j+j),\qquad
 \dim_{\R}\bigcup_j X_j=\max_{X_j\ne\varnothing}\dim_{\R}X_j .
\]
Indeed, over each $X_j$ one can partition the base into finitely
many semialgebraic pieces on which the projection is a product
with a $j$-dimensional fiber. Thus a lower bound $j\geq h$ on
every fiber gives the upper bound $d+f-h$ on the image. Equality
holds if the pairs over $X_h$ have full dimension $d+f$.

For finitely many types we take the largest image dimension, even
when the images overlap. We apply this rule first to the main
sequence and then to the branches, treating the three real
orthogonal witness equations together. \Cref{tab:all-class-dimensions}
collects the results.
\subsection{General matrices, Hermitian matrices, and real spectra}
$M_n(\C)$ has real dimension $2n^2$. A Hermitian matrix has $n$ real
diagonal entries and $n(n-1)/2$ complex upper entries, giving $n^2$.
For a simple real spectrum write
\begin{equation}
 A=VDV^{-1},\quad V\in\GL(n,\C),\quad D=\diag(\lambda_1,\ldots,\lambda_n),
 \quad\lambda_j\in\R.
\end{equation}
The eigenvalues contribute $n$, $V$ contributes $2n^2$, and independent
nonzero complex rescalings of its columns remove $2n$. Eigenvalue
permutations are discrete. For $n=2$, the resulting six-real-parameter
count is realized explicitly in \cite{WangChiaZhang,WangIJTP,WangRSTA}; the inequalities
for spectral reality and the restrictions defining real parity must still
be checked separately. Thus
\begin{equation}
 \boxed{\dim_{\R}\RR=\dim_{\R}\QQ=2n^2-n\quad\text{generically}.}
\end{equation}
For a real characteristic polynomial with simple roots, real eigenvalues
and conjugate pairs together contribute $n$ real spectral parameters, so
the same count gives $\dim\CC=\dim\GG=2n^2-n$ on their generic strata.

For a fixed Jordan type with complex centralizer dimension $c$, the orbit
has real dimension $2(n^2-c)$. Since $c\geq n$, adding the real spectral
parameters does not produce a larger-dimensional defective stratum.
This justifies speaking of the simple-spectrum count as the dimension of
the whole semialgebraic family, while retaining the singular strata.
For $\CC$ this recovers the count in \cite{GraefeRandom}, where
PT symmetry denotes reality of the characteristic polynomial.
The dimension count does not make $\CC$ a linear space.
Already $E_{12}$ and $\mathrm iE_{21}$ in size two have
characteristic polynomial $t^2$ separately, while their sum gives
$t^2-\mathrm i$.

\subsection{The Schur count}
In $A=U(D+N)U^\dagger$ with simple real diagonal $D$,
\begin{center}
\begin{tabular}{@{}lr@{}}\toprule
Object&Real parameters\\\midrule
$U\in U(n)$&$n^2$\\
Real diagonal $D$&$n$\\
Strictly upper complex $N$&$n(n-1)$\\
Diagonal-unitary redundancy&$-n$\\\midrule
Total&$2n^2-n$\\\bottomrule
\end{tabular}
\end{center}
Indeed $U\mapsto UQ$, $N\mapsto Q^\dagger NQ$ with diagonal unitary $Q$
leaves $A$ unchanged. For an ordered simple spectrum there is no further
continuous redundancy. Setting $N=0$ recovers $n^2$ for Hermitian matrices.

\subsection{The redundancy of a variable positive metric}
For fixed $\eta>0$, $A\mapsto\eta^{1/2}A\eta^{-1/2}$ identifies the
metric-self-adjoint matrices with Hermitian matrices, giving $n^2$.
The positive metric itself has $n^2$ parameters, so pairs $(A,\eta)$ have
$2n^2$. But a simple real-spectrum $A$ has the $n$-parameter family
\eqref{eq:all-metrics}. Removing this fiber gives $2n^2-n$.
This is the metric version of the eigenvector-rescaling redundancy.

\subsection{Nonnegativity and diagonal positive metrics}
\label{sec:metric-refinement-counts}
\begin{proposition}[Dimensions of the two metric refinements]
\label{prop:metric-dimensions}
For every $n\geq1$,
\begin{equation}
 \boxed{\dim_{\R}\Nzero=2n^2-n,\qquad \dim_{\R}\QD=n^2+n-1.}
 \label{eq:metric-dimensions}
\end{equation}
For $n\geq2$ the defective part $\Nzero\setminus\QQ$ has dimension
$2n^2-n-2$. In $\QD$ a prescribed labelled support graph with $e$
edges and $c$ connected components has dimension $2n+2e-c$.
\end{proposition}
\begin{proof}
\emph{Nonnegativity in a variable form.}
The inclusions $\QQ\subseteq\Nzero\subseteq\RR$ give the first
dimension immediately. To locate the extra matrices, fix $k$ blocks
$J_2(0)$, $\ell$ scalar zeros and $d$ distinct nonzero real
eigenvalues of multiplicities $b_1,\ldots,b_d$. Thus
$2k+\ell+\sum_i b_i=n$. All the nonzero eigenvalues are semisimple.
The complex dimension of the centralizer is
\[
 z=(k+\ell)^2+k^2+\sum_{i=1}^d b_i^2 .
\]
Indeed, blocks of lengths $s,t$ at the same eigenvalue contribute
$\min(s,t)$ for each ordered pair, and different eigenvalues do
not interact. At zero there are $k+\ell$ blocks of length at
least one and $k$ of length at least two. Adding the $d$ free
eigenvalues to the similarity orbit gives $2(n^2-z)+d$.
For fixed $k,\ell$ this is largest when all nonzero eigenvalues
are simple. Substitution of $d=n-2k-\ell$ gives
\begin{equation}
 2n^2-n-\bigl[2(k+\ell)^2+2k^2-2k-\ell\bigr].
 \label{eq:Nzero-strata}
\end{equation}
Defectiveness requires $k\geq1$. The bracket then has minimum $2$
at $k=1,\ell=0$, attained by $J_2(0)$ together with $n-2$ distinct
nonzero real scalars. For $n=1$ the defective part is empty.

\emph{A diagonal positive metric.}
Fix the graph of nonzero off-diagonal pairs in \cref{thm:QD-cycles},
including isolated vertices in $c$. Write
\[
 A=D^{-1/2}HD^{1/2},\qquad H=H^\dagger,\qquad
 D=\diag(d_1,\ldots,d_n)>0 .
\]
On this support $H$ has $n$ real diagonal entries and one nonzero
complex entry per edge, giving $n+2e$ real parameters. Multiplying
all $d_i$ in any one component by a common positive scalar leaves
$A$ unchanged. Fix one root weight to be $1$ in each component.
The remaining $n-c$ weights are then uniquely recovered from $A$,
since $d_j/d_i=r_{ij}$ in \eqref{eq:QD-ratios} along a spanning
forest. This also recovers $H$, so the normalized parametrization
is bijective with a semialgebraic inverse. Hence
\begin{equation}
 \dim_{\R}\{A\in\QD\text{ with this support}\}
   =(n+2e)+(n-c)=2n+2e-c .
 \label{eq:QD-support-dimension}
\end{equation}
The complete graph attains both $e=n(n-1)/2$ and $c=1$.
This gives the second dimension in \eqref{eq:metric-dimensions}.
\end{proof}
Thus allowing an arbitrary positive diagonal metric adds $n-1$
parameters to $\HH$. Allowing a general positive metric adds a
further $(n-1)^2$ to reach $\QQ$. The next step to $\Nzero$
changes only the allowed Jordan structure at zero.

\subsection{Complex antilinear involutions}
By \eqref{eq:involution-real-form}, complex matrices satisfying
$SS^{*}=I$ form the homogeneous space
\begin{equation}
 \GL(n,\C)/\GL(n,\R),
\end{equation}
of real dimension $n^2$. For fixed $SK$, its commuting complex-linear
matrices are real matrices in a suitable complex basis and have $n^2$
real parameters. Pairs $(A,S)$ therefore have dimension $2n^2$.

For simple real eigenvalues, the involutions commuting with $A$ have $n$
independent eigenvector phases. For a simple nonreal pair, the intertwiner
in its two eigenvector coordinates has off-diagonal entries $c$ and
$1/c^{*}$, with $c\in\C^\times$, giving two real parameters per
pair. Thus the generic fiber has dimension $n$ in either spectral type.
Removing it gives $2n^2-n$, not $2n^2$.

\subsection{Real-conjugate-symmetric matrices}
\label{sec:ER-parameters}
A finite union of normalized witness types gives the upper bound.
The fixed-signature construction for \eqref{eq:real-parity-dim}
in the next subsection supplies the matching lower bound.
The normalization \eqref{eq:ER-normal-form} supplies witness types
$(p,q,m)$ with $p+q+2m=n$. The real similarity orbit of
$\diag(I_p,-I_q,J_m)$ has dimension
$n^2-p^2-q^2-2m^2$, because its real centralizer group is
$GL(p,\R)\times GL(q,\R)\times GL(m,\C)$.
For a fixed normalized witness the matrix space has real dimension
$(p+q)^2+4m^2$: the positive-square block is a PT real form and
the negative-square block is an $m\times m$ quaternionic matrix,
with its two complex blocks displayed in \eqref{eq:ER-explicit-block-form}.
Therefore the pairs $(A,S_0)$ have dimension
\begin{equation}
 n^2+2pq+2m^2\leq n^2+2\lfloor n^2/4\rfloor.
 \label{eq:ER-parameter-bound}
\end{equation}
Projection to $A$ cannot increase dimension. There are finitely
many witness types. A balanced parity signature in $\PP\subseteq\EE$
attains the upper bound by the finite-fiber argument for
\eqref{eq:real-parity-dim} below. Consequently
\begin{equation}
 \boxed{\dim_{\R}\EE=n^2+2\lfloor n^2/4\rfloor
           \quad\text{as a maximal generic dimension}.}
 \label{eq:ER-parameter-count}
\end{equation}
For the inequality use $2pq\leq(p+q)^2/2$ and
$2m(2m-n)\leq0$, with integer rounding. Equality of the maximal
dimensions of $\EE$ and $\PP$ does not make the two classes equal.
The individual witness-type bounds need not all be attained after
projection, since a matrix may admit several inequivalent witnesses.

\subsection{Real involutions of a fixed signature}
For $S=RS_0R^{-1}$, $S_0=\diag(I_p,-I_q)$, the stabilizer is
$\GL(p,\R)\times\GL(q,\R)$. Its orbit has dimension
\begin{equation}
 n^2-p^2-q^2=2pq.
\end{equation}
For fixed $S$, the real block form \eqref{eq:parity-block} has
$p^2+q^2+2pq=n^2$ parameters. Hence
\begin{equation}
 \boxed{\dim{\PP}_{p,q}=n^2+2pq\quad\text{generically}.}\label{eq:real-parity-dim}
\end{equation}
There is no generic continuous symmetry fiber to subtract here. For
example choose $X$ with distinct real diagonal entries and a $Y$ whose
nonzero bipartite support graph is connected. Any two real parity
involutions have a product commuting with both $X,Y$; that common
commutant consists of scalars, so only a finite ambiguity remains.
The case $p=0$ or $q=0$ is simply real matrices with $S=\pm I$.
This generic count also appears in \cite[Table~I]{Deng}.
At size two, $\PP$ has the same dimension as $\mathcal J$
and is a proper subset of it \cite[Eq.~(B2)]{Deng}.

The distinct-real-spectrum region is open within the corresponding
real-matrix block family and is nonempty: start at a real diagonal matrix
with distinct entries. Thus
\begin{equation}
 \dim({\PP}_{p,q}\cap\RR)=\dim({\PP}_{p,q}\cap\QQ)=n^2+2pq
\end{equation}
on the generic real-spectrum region. Defective boundary strata have lower
dimension. Maximizing over $p+q=n$ gives $n^2+2\lfloor n^2/4\rfloor$.

\subsection{Orthogonal-parity PT symmetry}
If $SK$ is required to be antiunitary and $S$ real involutory, then
$S=S^{\mathsf{T}}$ is an orthogonal involution. Its signature orbit is the real
Grassmannian $O(n)/(O(p)\times O(q))$, of dimension $pq$. The
fixed-parity space still has dimension $n^2$. The connected
bipartite example above already uses an orthogonal parity, so the
finite-fiber argument applies here as well. Consequently
\[
 \dim_{\R}\PTO^{(p,q)}=n^2+pq,\qquad
 \dim_{\R}\PTO=n^2+\lfloor n^2/4\rfloor .
\]
Orthogonality removes $pq$ of the $2pq$ parity parameters.

\subsection{Unitary similarity to the adjoint}
An \emph{involutory Hermitian metric} of signature $(p,q)$
has unitary orbit $U(n)/(U(p)\times U(q))$ of dimension $2pq$.
For fixed metric the self-adjoint matrices have $n^2$ parameters. This
explains the same signature count $n^2+2pq$ for the unitary-adjoint-similar class $\mathcal J$ in \cite{WangChiaZhang,Deng}, without identifying it with $\PP$ as a set.
In particular the three-level count of thirteen in \cite{WangChiaZhang}
concerns $\mathcal J$. The general real-spectrum class has dimension
fifteen. To count matrices from pairs we still need to determine
the dimension of a generic metric fiber.

By \eqref{eq:J-unitary-block-form}, a fixed metric gives
$p^2+q^2+2pq=n^2$ real parameters. Thus pairs $(A,M)$ have dimension
$n^2+2pq$. When $p,q>0$, choose $A=H+\mathrm iG$ with $H$ real
diagonal and simple, and $G=G^\dagger$ supported across the two sign
blocks with a connected bipartite support graph. Its joint commutant
with $H,G$ consists of scalars: commutation with $H$ makes a matrix
diagonal, and each nonzero edge equates the corresponding diagonal entries.
Any two Hermitian involutory metrics $M_1,M_2$ for the same $A$ have
unitary product commuting with $A,A^\dagger$, hence scalar. Therefore
$M_2=\pm M_1$. The scalar-joint-commutant condition is open, since it
is the maximal-rank condition for a linear commutator system, so this
zero-dimensional fiber persists on an open set. Projection from pairs
to matrices attains the incidence dimension. If $p=0$ or $q=0$,
the prescribed signature admits only $M=\pm I$, and the same conclusion
is immediate. Consequently
\begin{equation}
 \dim_{\R}\mathcal J_{p,q}=n^2+2pq,\qquad
 \dim_{\R}\mathcal J=n^2+2\lfloor n^2/4\rfloor.
 \label{eq:J-parameter-count}
\end{equation}
The first formula counts matrices admitting a metric of the specified
signature; those signature families need not be disjoint. The second
is their maximal semialgebraic dimension, not a global manifold claim.

\subsection{Real orthogonal witnesses for three equations}
\label{sec:JO-parameters}
For each equation $AO=OF(A)$ we allow $O$ to range over $O(n)$.
The witness orbits are the same for all three equations, while
the dimension for fixed $O$ depends on the target $F(A)$.

\begin{theorem}[Dimensions for real orthogonal witnesses]
\label{thm:JO-dimension}
For every $n\geq1$,
\begin{align}
 \dim_{\R}\JS=\dim_{\R}\JO=\dim_{\R}\UO=\dim_{\R}\PTO
   &=n^2+\lfloor n^2/4\rfloor, \label{eq:JO-dimension}\\
 \dim_{\R}\VO&=n(n+1)+\lfloor n^2/4\rfloor .
 \label{eq:VO-dimension}
\end{align}
Each maximum is attained by the family admitting a real orthogonal
involution of balanced signature, $|p-q|\leq1$.
In each of $\JO,\UO,\VO$, the matrices admitting no
involutory orthogonal witness have strictly smaller dimension
whenever this exceptional set is nonempty.
\end{theorem}
\begin{proof}
\emph{Normalize the witness.}
Take $F(A)=A^\dagger,A^*,A^{\mathsf T}$ for $\JO,\UO,\VO$,
respectively. The equation $AO=OF(A)$ also gives $F(A)O=OA$.
For the first and third equations take the adjoint and transpose,
respectively, and use $O^{-1}=O^{\mathsf T}$. For the second,
take the complex conjugate and use reality of $O$. Hence $O^2$
commutes with $A$ and $F(A)$ and, by orthogonality, with $A^\dagger$.

The real orthogonal splitting into $W=\ker(I+O^2)$ and its
orthogonal complement therefore reduces $A$ after complexification.
On $W^\perp$ the principal square root $R=(O^2)^{1/2}$ is real
orthogonal. The eigenvalues of the restricted $O^2$ avoid $-1$,
and their principal square roots have modulus one and occur in
conjugate pairs or equal $1$. Interpolation makes $R$ a real
polynomial in the restricted $O^2$, commuting with $A,F(A),O$.
Replacing $O$ there by $OR^{-1}$ preserves the equation and gives
an involution. On $W$ retain $O$, which squares to $-I$.

Thus it suffices to count the finitely many real orthogonal
similarity types
\begin{equation}
 O_0=S\oplus\mathfrak J_m,\qquad S=\diag(I_p,-I_q),\qquad
 \mathfrak J_m=\begin{pmatrix}0&I_m\\-I_m&0\end{pmatrix},
 \quad a=p+q,\quad a+2m=n .
 \label{eq:JO-normalized-count-types}
\end{equation}
As in \cref{prop:skew-parent-sums}, we group the first vectors of
the orthogonal pairs on $W$ together. Zero-sized blocks are omitted.
A given $A$ may admit more than one type. The types with $m=0$
give precisely $\JS$ for the adjoint equation by
\eqref{eq:adjoint-both-signs}, and $\PTO$ for the conjugation
equation by definition.

\emph{Count the pairs.}
The stabilizer of $O_0$ in $O(n)$ is
$O(p)\times O(q)\times U(m)$, where $U(m)$ acts by the real
orthogonal transformations commuting with $\mathfrak J_m$.
The orbit therefore has dimension
\[
 \frac{n(n-1)}2-\frac{p(p-1)}2-\frac{q(q-1)}2-m^2
 =pq+2am+m^2-m.
\]
For fixed $O_0$, commutation with $O_0^2$ forces
$A=A_+\oplus A_-$ on the $a$- and $2m$-dimensional summands.
The real dimensions of the two spaces are
\[
 \begin{array}{c|c|cc}
 \text{Class}& F(A) & A_+ & A_-\\ \hline
 \JO & A^\dagger     & a^2 & 4m^2\\
 \UO & A^*           & a^2 & 4m^2\\
 \VO & A^{\mathsf T} & a(a+1) & 2m(2m-1)
 \end{array}
\]
For $\JO$ the two Hermitian involutory metrics are $S$ and
$\mathrm i\mathfrak J_m$. Multiplication by the metric identifies
each space with the Hermitian matrices of its size. For $\UO$
the first block has the PT form \eqref{eq:parity-block}, and the
second has two free complex $m\times m$ blocks by
\eqref{eq:three-skew-forms}. For $\VO$ the equation says exactly
that $A_+S$ is complex symmetric and $A_-\mathfrak J_m$ complex
skew-symmetric. These products have $a(a+1)/2$ and $2m(2m-1)/2$
independent complex entries, respectively.

Adding the orbit dimension gives the dimension of the pairs
$(A,O)$ of the chosen type for either $\JO$ or $\UO$,
\begin{equation}
 D_{p,q,m}=n^2+pq-2am+m^2-m.
 \label{eq:JO-incidence-bound}
\end{equation}
For $\VO$ the dimension is $D_{p,q,m}+a-2m$. Subtracting these
pair dimensions from the proposed maxima gives
\begin{align*}
 n^2+\lfloor n^2/4\rfloor-D_{p,q,m}
    &=\lfloor a^2/4\rfloor-pq+3am+m,\\
 n(n+1)+\lfloor n^2/4\rfloor-(D_{p,q,m}+a-2m)
    &=\lfloor a^2/4\rfloor-pq+3am+5m .
\end{align*}
Both differences are nonnegative and strictly positive if $m>0$.
Projection to $A$ cannot increase dimension. The finite union of
these images proves the upper bounds and the assertion about
matrices with no involutory witness.

\emph{Attain the bounds.}
For $m=0$ the orbit of $S$ has dimension $pq$. If $pq=0$ the
witness is fixed at $I$ or $-I$ for the chosen signature.
Otherwise choose a real diagonal $H$ with distinct entries, and
use a connected bipartite graph across the two sign blocks. Let
$G$ be real symmetric and $B$ real skew-symmetric, each supported
exactly on its edges. Then
\[
 \begin{array}{c|c|c}
  \text{Equation}& A & \text{Identity}\\ \hline
  \text{adjoint and conjugation}&H+\mathrm iG& AS=SA^\dagger=SA^*\\
  \text{transpose}&H+B&AS=SA^{\mathsf T}
 \end{array}
\]
Indeed $H$ commutes with $S$, whereas $G$ and $B$ anticommute
with it. In either example the joint commutant of $A,A^\dagger$
consists of scalars. Commuting with their average $H$ forces a
matrix to be diagonal, and commuting with their difference
equates its diagonal entries along every edge.

For any two orthogonal witnesses $O_1,O_2$ of the same equation,
$O_1O_2^{\mathsf T}$ commutes with $A$. Being unitary, it also
commutes with $A^\dagger$. At a scalar joint commutant the product
must therefore be $\pm I$. This finite-fiber condition holds on
a nonempty open part of the pair space, since maximal rank of
the joint commutator system is open. Hence at each signature
the matrix dimensions for $m=0$ are $n^2+pq$ for adjoint and
conjugation, and $n(n+1)+pq$ for transposition. Maximizing $pq$
proves both formulas.
\end{proof}
In particular, $\JO\setminus\JS$ and $\UO\setminus\PTO$ are
nonempty for every $n\geq2$ by
\cref{prop:intertwiner-asymmetry,prop:real-antiunitary}, yet
both have dimension below the common maximum in \eqref{eq:JO-dimension}.
For $\VO$ the involutory part already has $n$ more parameters
than its adjoint and conjugation counterparts.

\subsection{Symmetric-unitary intertwiners and their phase redundancy}
\label{sec:UAp-parameters}
For the class characterized in \cite{IkramovReal}, we count the
pairs of a matrix and a witness and then remove the phase freedom.
The symmetric unitary matrices form $U(n)/O(n)$, of real dimension
$n(n+1)/2$. For a fixed such witness $U$, the matrices commuting
with $UK$ are real matrices in an orthonormal real basis, with
$n^2$ real parameters. Hence the incidence space of pairs $(A,U)$
has dimension $n^2+n(n+1)/2$.

For a unitarily irreducible $A\in\US$, its commuting antiunitary
involutions are unique up to phase: the product of two is a
unitary in the joint commutant of $A,A^\dagger$, and hence scalar.
Conversely every phase multiple remains an antiunitary involution.
The fiber therefore has real dimension one, not zero. Such
irreducible real matrices form an open dense subset: the full
matrix algebra generated by a real Jordan shift and its transpose
already supplies an example, and the corresponding nonzero
word-span minor is a polynomial open condition. The resulting
generic real dimension is
\begin{equation}
 \boxed{\dim_{\R}\US=n^2+\frac{n(n+1)}2-1
 =\frac{3n^2+n-2}{2}.}
 \label{eq:UAp-dimension}
\end{equation}
At every point the phase fiber has dimension at least one, so
other fibers cannot create a larger-dimensional stratum. This
also gives $1$ at $n=1$. Reducible points may have larger witness
fibers; the formula is not a claim that the whole class is a
smooth manifold. The generic count uses unitary irreducibility,
not a requirement of distinct eigenvalues or real spectrum.

\subsection{General antiunitary symmetry: real and quaternionic sectors}
\label{sec:UA-parameters}
With the involutory count established, the real/quaternionic decomposition
of \cref{prop:UA-criteria} controls the dimension of the larger class.
\begin{theorem}[Dimension of the antiunitary class]
\label{thm:UA-dimension}
For every $n\geq1$,
\begin{equation}
 \boxed{\dim_{\R}\UA=\dim_{\R}\US
 =\frac{3n^2+n-2}{2}.}
 \label{eq:UA-dimension}
\end{equation}
If $\UA\setminus\US$ is nonempty, it has strictly smaller
dimension than this maximum.
\end{theorem}
\begin{proof}
By \cref{prop:UA-criteria}, every $A\in\UA$ admits, after a
unitary change of basis, a commuting antiunitary
\[
 \Theta_0=\diag(I_r,\mathfrak J_m)K,\qquad r+2m=n,
\]
where $\mathfrak J_m$ is as in \eqref{eq:JO-normalized-count-types}.
Here $\Theta_0^2=\diag(I_r,-I_{2m})$, so a commuting complex-linear
matrix is block diagonal. Its real block has dimension $r^2$;
its quaternionic-representation block has dimension $4m^2$.

Under unitary changes of basis the coefficient transforms by
unitary congruence. Its stabilizer is
$O(r)\times\operatorname{Sp}(m)$, where $\operatorname{Sp}(m)$
is the compact quaternionic unitary group, of dimension $m(2m+1)$.
For example, its Lie algebra has a skew-Hermitian complex block
with $m^2$ parameters and a complex-symmetric block with $m(m+1)$
parameters. Thus the witness orbit has dimension
\[
 n^2-\frac{r(r-1)}2-m(2m+1),
\]
and the incidence space of matrices and such witnesses has dimension
\begin{equation}
 E_{r,m}=n^2+\frac{r(r+1)}2+2m^2-m.
 \label{eq:UA-incidence-dimension}
\end{equation}

At least one real parameter must be removed from every nonempty
witness fiber. Indeed $\mathrm{e}^{\mathrm it}\Theta$ commutes with the same
$A$, is still antiunitary, and has the same square as $\Theta$.
Its coefficient stays in the same congruence orbit, realized by
the scalar unitary change $\mathrm{e}^{\mathrm it/2}I$. This is a genuine
circle of distinct witnesses. Consequently the matrix image of
each type has dimension at most $E_{r,m}-1$. Relative to the
already proved involutory dimension $d_{\mathrm S}=(3n^2+n-2)/2$,
\begin{equation}
 d_{\mathrm S}-(E_{r,m}-1)=2m(r+1)\geq0.
 \label{eq:UA-type-deficit}
\end{equation}
The union has finitely many types. The type $m=0$ is precisely
$\US$ and attains $d_{\mathrm S}$ by \eqref{eq:UAp-dimension};
all types with $m>0$ have smaller upper bounds. This proves the
dimension equality. A matrix outside $\US$ cannot have a type
with $m=0$, so the finite union of the remaining images also proves
the strict dimension bound for $\UA\setminus\US$.
\end{proof}
For a mixed type with $r,m>0$, the phases on the two square sectors
can be varied independently, giving the stronger upper bound
$E_{r,m}-2$. No assertion of an exact dimension for each individual
type is needed: further witness redundancy can lower its image dimension.
The equality of total dimensions does not remove the square obstruction:
$\UA=\US$ through dimension three but $\US\subsetneq\UA$ from
dimension four, as proved in \cref{prop:UA-position}.
The symmetric unitary coefficients form a compact set. Along a
convergent sequence of matrices in $\US$, a subsequence of the
coefficients converges and preserves the witness equation in the
limit. Thus $\US$ is closed. It cannot be dense in $\UA$ once the two differ.
\Cref{thm:difference-dimensions} gives the exact dimension of the
complementary part.

\subsection{Unitary similarity to the transpose}
\label{sec:VT-parameters}
The transpose and antiunitary equations have the same witness
orbits under unitary congruence. For a fixed symmetric unitary
witness, however, the transpose equation leaves a complex-symmetric
matrix free in a suitable orthonormal basis. This changes the
count by $n$ real parameters.

We use the unitary transpose decomposition \cite{GarciaTener}. For the real orthogonal orbit inside the complex-symmetric slice see \cite[Lemma~3.2]{OLoughlinDimension}. The count below also bounds the remaining witness types.
\begin{theorem}[Dimensions of the unitary transpose classes]
\label{thm:VT-dimension}
For every $n\geq1$,
\begin{equation}
 \boxed{\dim_{\R}\VT=\dim_{\R}\VS=\frac{3n(n+1)}2-1.}
 \label{eq:VT-dimension}
\end{equation}
The difference $\VT\setminus\VS$, when nonempty, has strictly
smaller dimension.
\end{theorem}
\begin{proof}
\emph{Symmetric witnesses.}
For $\VS$ write $V=LL^{\mathsf T}$ with $L$ unitary.
Then $AV=VA^{\mathsf T}$ is equivalent to $L^\dagger AL$
being complex symmetric. The witness orbit $U(n)/O(n)$ has
real dimension $n(n+1)/2$ and the fixed-witness matrix space
has dimension $n(n+1)$. Thus the pairs have dimension
$3n(n+1)/2$. Every nonempty fiber contains the circle
$\mathrm{e}^{\mathrm i t}V$, so we must subtract at least one.

To see that one suffices, take $V=I$ and $A=H+\mathrm iG$
with $H$ real diagonal with distinct entries and $G$ real
symmetric with connected support. This $A$ is complex symmetric,
and its joint commutant with $A^\dagger$ is scalar by the
connected-graph argument in \cref{thm:JO-dimension}. For any
two unitary transpose witnesses $V_1,V_2$, the unitary product
$V_1V_2^\dagger$ commutes with $A$ and hence with $A^\dagger$.
It is therefore a scalar phase at this example and throughout
a nonempty relatively open part of the pair space. There the
fiber is exactly a circle. This proves the formula for $\VS$,
including the scalar case.

\emph{All unitary witnesses.}
By \eqref{eq:three-parent-sums} every member of $\VT$ has
a witness of the form
\[
 V=L V_0 L^{\mathsf T},\qquad
 V_0=I_r\oplus\mathfrak J_m,\qquad
 L\in U(n),\qquad b=2m,\quad r+b=n .
\]
Indeed, the unitary change $A\mapsto L^\dagger AL$ carries
$V$ to $L^\dagger V L^*$. Since $A$ commutes with $VV^*$,
the matrix in these coordinates splits along the two eigenspaces
of $V_0V_0^*=I_r\oplus(-I_b)$. The first block is complex
symmetric and the second becomes complex skew-symmetric upon
right multiplication by $\mathfrak J_m$. Thus for fixed $V$
there are $r(r+1)+b(b-1)$ real matrix parameters.

The stabilizer of $V_0$ under unitary congruence is
$O(r)\times\operatorname{Sp}(m)$ as in \cref{sec:UA-parameters}.
Its two factors have dimensions $r(r-1)/2$ and $b(b+1)/2$.
Consequently the pair dimension is
\begin{align}
 T_{r,b}
 &= n^2-\frac{r(r-1)}2-\frac{b(b+1)}2+r(r+1)+b(b-1)\notag\\
 &= \frac{3n(n+1)}2-b(r+3).
 \label{eq:VT-incidence-dimension}
\end{align}
Multiplying $L$ by $\mathrm{e}^{\mathrm i t/2}$ realizes the entire phase
circle of $V$ within this orbit. The image therefore has dimension
at most $T_{r,b}-1$. When both blocks occur, their phases can
even be varied independently. Every $b>0$ gives a strict loss
of at least $b(r+3)$ relative to $\dim_{\R}\VS$. There are only
finitely many such types, while $b=0$ gives exactly $\VS$.
This proves both assertions.
\end{proof}
The common codimension in $M_n(\C)$ is $(n-1)(n-2)/2$.
For example, at $n=3$ the transpose condition costs one real
parameter. At $n=8$ the two classes first differ as sets, by
\cite[Corollary~2.3]{GarciaTener} and the block $L_8$ in
\cref{prop:skew-union-thresholds}, even though their maximal
dimensions still agree.

\subsection{Complex-symmetric families}
\label{sec:symmetric-counts}
The symmetric-family count uses the complex orthogonal
diagonalization \eqref{eq:symmetric-orthogonal-diagonalization}, which
rests on the classical reduction in \cref{lem:symmetric-similarity}.

The unrestricted symmetric class has $n(n+1)/2$ complex entries, hence
$n(n+1)$ real parameters. For distinct real $D$, the group $O(n,\C)$ has
real dimension $n(n-1)$ and the stabilizer of $D$ is discrete. Adding $n$
real eigenvalues gives $n^2$ for the simple-real-spectrum symmetric class.
The Hermitian intersection instead has dimension $n(n+1)/2$.

For a fixed real symmetric involutory parity of signature $(p,q)$,
the symmetric PT block form is
\begin{equation}
 \begin{pmatrix}B&\mathrm{i}C\\\mathrm{i}C^{\mathsf{T}}&E\end{pmatrix},\qquad B=B^{\mathsf{T}},\quad E=E^{\mathsf{T}},\quad B,C,E\text{ real},
\end{equation}
of real dimension $n(n+1)/2$. Varying the orthogonal parity contributes
$pq$. Indeed the connected example $H+\mathrm iG$ in
\cref{thm:JO-dimension} is itself complex symmetric and has only
finitely many orthogonal parities. The cases $pq=0$ have fixed
parity. Thus the symmetric family with a real involutory parity of
the specified signature has dimension $n(n+1)/2+pq$, using the
signature-preserving reduction of \cref{lem:polar-parity}.
In dimension three the maximum is $8$, whereas complex-symmetric
simple-real-spectrum matrices have dimension $9$.
Thus even within the symmetric real-spectrum family, real parity is an
additional restriction in higher dimensions. 
The count alone does not locate a separating matrix.
\Cref{eq:symmetric-Q-outside-PT-three} gives an explicit
three-level obstruction.

\subsection{Comparison of the twenty-one classes}
\label{sec:dimension-comparison}
\Cref{tab:all-class-dimensions} uses the ordering of
\cref{def:hierarchy-classes}. The ambient space has $2n^2$
real parameters. At $n=1$ the four transpose classes consist
of all complex scalars, and every other class consists of the
real scalars.

\begin{table}[htbp]
\centering
\caption{Maximal real dimensions in fixed coordinates.
Here $h=\lfloor n^2/4\rfloor$. The four numerical columns give
the dimension at the indicated matrix size.}
\label{tab:all-class-dimensions}
\small
\setlength{\tabcolsep}{4pt}
\renewcommand{\arraystretch}{1.10}
\begin{tabularx}{\linewidth}{@{}l>{\raggedright\arraybackslash}Xlrrrr@{}}
\toprule
Class & Condition & Dimension & $n=2$ & $n=3$ & $n=4$ & $n=8$\\
\midrule
\multicolumn{7}{@{}l}{\emph{Main sequence}}\\
$\CC$ & Real characteristic polynomial & $2n^2-n$ & 6 & 15 & 28 & 120\\
$\GG$ & Pseudo-Hermitian & $2n^2-n$ & 6 & 15 & 28 & 120\\
$\RR$ & Real spectrum & $2n^2-n$ & 6 & 15 & 28 & 120\\
$\Nzero$ & Nonnegative in a Hermitian form & $2n^2-n$ & 6 & 15 & 28 & 120\\
$\QQ$ & Quasi-Hermitian & $2n^2-n$ & 6 & 15 & 28 & 120\\
$\QD$ & Diagonal positive metric & $n^2+n-1$ & 5 & 11 & 19 & 71\\
$\HH$ & Hermitian & $n^2$ & 4 & 9 & 16 & 64\\
$\RSym$ & Real symmetric & $n(n+1)/2$ & 3 & 6 & 10 & 36\\
\midrule
\multicolumn{7}{@{}l}{\emph{Real conjugation branch}}\\
$\EE$ & Real invertible witness & $n^2+2h$ & 6 & 13 & 24 & 96\\
$\PP$ & Real involutory parity & $n^2+2h$ & 6 & 13 & 24 & 96\\
$\PTO$ & Orthogonal parity & $n^2+h$ & 5 & 11 & 20 & 80\\
\midrule
\multicolumn{7}{@{}l}{\emph{Adjoint branch}}\\
$\mathcal J$ & Unitary adjoint witness & $n^2+2h$ & 6 & 13 & 24 & 96\\
$\JO$ & Orthogonal adjoint witness & $n^2+h$ & 5 & 11 & 20 & 80\\
$\JS$ & Symmetric unitary adjoint witness & $n^2+h$ & 5 & 11 & 20 & 80\\
\midrule
\multicolumn{7}{@{}l}{\emph{Antiunitary branch}}\\
$\UA$ & Antiunitary symmetry & $(3n^2+n-2)/2$ & 6 & 14 & 25 & 99\\
$\US$ & Involutory antiunitary symmetry & $(3n^2+n-2)/2$ & 6 & 14 & 25 & 99\\
$\UO$ & Real orthogonal coefficient & $n^2+h$ & 5 & 11 & 20 & 80\\
\midrule
\multicolumn{7}{@{}l}{\emph{Transpose branch}}\\
$\VT$ & Unitary transpose witness & $3n(n+1)/2-1$ & 8 & 17 & 29 & 107\\
$\VS$ & Symmetric unitary transpose witness & $3n(n+1)/2-1$ & 8 & 17 & 29 & 107\\
$\VO$ & Orthogonal transpose witness & $n(n+1)+h$ & 7 & 14 & 24 & 88\\
$\CSym$ & Complex symmetric & $n(n+1)$ & 6 & 12 & 20 & 72\\
\bottomrule
\end{tabularx}
\end{table}

For a specified signature $(p,q)$, $p+q=n$, replace $h$ by $pq$
in the rows for $\PP,\PTO,\mathcal J,\JS$. For $\JS$ use the
signature of the real symmetric involution in
\eqref{eq:adjoint-both-signs}. In the $\JO,\UO,\VO$ rows
the same substitution counts the subfamily admitting a real
orthogonal \emph{involution} of that signature. The upper bounds
in \cref{thm:JO-dimension,thm:UA-dimension,thm:VT-dimension}
explain why allowing the other witness types does not increase
the maxima. Two useful comparisons are the real-entry matrices,
with or without a simple-real-spectrum restriction, and the
complex-symmetric matrices with simple real spectrum. Both
families have dimension $n^2$.

Equal dimensions have different explanations. For instance,
$\Nzero\setminus\QQ$ loses two parameters, while for $n\geq2$
the difference $\GG\setminus\RR$ has the full dimension $2n^2-n$.
In the latter case one can take a simple conjugate pair and $n-2$
distinct real eigenvalues. The dimensions measure neither areas
in the Euler diagrams nor numbers of realizable catalogue codes.
\FloatBarrier

% Included in the parameter survey of 02_classification.tex.
\subsection{Dimensions of five strict differences}
\label{sec:difference-dimensions}

The pairs of nested classes considered here have equal dimensions
in \cref{tab:all-class-dimensions}. How many real parameters remain
when we explicitly exclude the smaller class? The answer depends
on the witness equation and on whether $n$ is even or odd.

\begin{theorem}[Five strict differences]
\label{thm:difference-dimensions}
Put $m=\lfloor n/2\rfloor$, $h=\lfloor n^2/4\rfloor$ and
\[
 d_U=\dim_{\R}\UA=\frac{3n^2+n-2}{2},\qquad
 d_V=\dim_{\R}\VT=\frac{3n(n+1)}{2}-1 .
\]
Each row gives the first size at which the difference is nonempty
and its maximal real dimension at every size from then on.
\begin{center}
\begin{tabular}{@{}lccc@{}}
\toprule
Difference & First size & Even $n$ & Odd $n$\\
\midrule
$\EE\setminus\PP$ & $2$ & $n^2+2m^2$ & $n^2+2m^2$\\
$\JO\setminus\JS$ & $2$ & $n^2+h-m$ & $n^2+h-4m$\\
$\UO\setminus\PTO$ & $2$ & $n^2+h-m$ & $n^2+h-4m$\\
$\UA\setminus\US$ & $4$ & $d_U-n$ & $d_U-(2n-1)$\\
$\VT\setminus\VS$ & $8$ & $d_V-3n$ & $d_V-(4n-3)$\\
\bottomrule
\end{tabular}
\end{center}
In particular, $\EE\setminus\PP$ has the full dimension of $\EE$
for even $n$. For odd $n\ge3$ its dimension is smaller by $n-1$.
\end{theorem}

\begin{proof}
Write $n=2m+\epsilon$ with $\epsilon\in\{0,1\}$. For each row
we first find the largest dimension allowed by the normalized
witness types. We then show that the type with a negative-square
summand of size $2m$ attains this bound.

\emph{Upper bounds for the real witnesses.}
For $\EE$ use the normal form \eqref{eq:ER-normal-form} with
$p+q+2k=n$. For $\JO$ and $\UO$ use
\eqref{eq:JO-normalized-count-types} with the same convention.
In all three rows $k=0$ would give the excluded involution.
For the adjoint equation this uses the equivalence between a
symmetric unitary witness and a real orthogonal involution
in \eqref{eq:adjoint-both-signs}. Thus $1\le k\le m$.

For $\EE$ the pair dimension in \eqref{eq:ER-parameter-bound}
is $n^2+2pq+2k^2$. Since $p+q=2(m-k)+\epsilon$,
\[
 pq+k^2\le (m-k)(m-k+\epsilon)+k^2
          =m^2-(m-k)(2k-\epsilon)\le m^2.
\]
For $\JO$ and $\UO$ put $a=n-2k$. The difference between the
parent dimension and the pair dimension in
\eqref{eq:JO-incidence-bound} is
\begin{align*}
 n^2+h-D_{p,q,k}
   &=\lfloor a^2/4\rfloor-pq+k(3a+1)\\
   &\ge k(3a+1)\\
   &=m(3\epsilon+1)+(m-k)(6k-3\epsilon-1)\\
   &\ge m(3\epsilon+1).
\end{align*}
For $k=m$ we have $a=\epsilon$ and $pq=0$, giving equality
throughout.
Projection cannot increase dimension. Taking the finite union
of the images gives the first three bounds.

\emph{Upper bounds for the unitary witnesses.}
In the first two rows of \eqref{eq:three-parent-sums} let
$b=2k$ be the size of the skew-symmetric unitary block of the
coefficient, and let $r=n-b$ be the size of the symmetric block.
If the matrix on the $b$-dimensional summand admitted a symmetric
unitary witness as well, direct sum would put the full matrix
in the excluded class. By the lower bounds in
\cref{prop:skew-union-thresholds}, we need $b\ge4$ for
$\UA\setminus\US$ and $b\ge8$ for $\VT\setminus\VS$.

Set $d=1$ for conjugation and $d=3$ for transposition.
By \eqref{eq:UA-type-deficit} and
\eqref{eq:VT-incidence-dimension}, the loss in dimension
relative to $d_U$ or $d_V$ is at least
\[
 b(n-b+d)+\mathbf 1_{\{r>0\}}.
\]
Indeed, one scalar phase is always free on the skew block.
For $r>0$ the symmetric block carries another independent phase,
and both variations preserve the unitary congruence type.
For even $n$ we have
\[
 b(n-b+d)-nd=(n-b)(b-d)\ge0.
\]
For odd $n$ the second phase is always present, and
\[
 b(n-b+d)-(n-1)(1+d)=(n-1-b)(b-d-1)\ge0.
\]
In both cases the least loss allowed by the bound occurs at
$b=2m$. This gives the last two upper bounds.

\emph{When does projection attain a bound?}
Fix the maximizing type in each row. On its $2m$-dimensional
summand choose the coefficient
\[
 J=I_m\otimes J_0,\qquad
 J_0=\begin{pmatrix}0&1\\-1&0\end{pmatrix},\qquad
 Z=\diag(1,-1).
\]
This is $\mathfrak J_m$ with its paired vectors ordered
consecutively. In particular $J^2=-I_{2m}$ and $J^{\mathsf T}=-J$.
If $\epsilon=1$, append a one-dimensional summand with coefficient
$1$. Denote the resulting coefficient by $S_0$.

For two witnesses $S,S_0$ of the same equation $AS=SF(A)$,
the quotient $SS_0^{-1}$ commutes with $A$. If the witnesses
are unitary, this quotient also commutes with $A^\dagger$.
For real witnesses, commutation with $A=X+\mathrm iY$ implies
commutation with $X$ and $Y$ separately. Thus in the respective
cases the quotient belongs to the following commutant.
\[
\begin{array}{c|c|l}
\text{Parent}&\text{Field}&\text{Matrices to commute with}\\ \hline
\EE,\UO & \R & X,\ Y\\
\JO     & \R & X,\ Y,\ X^{\mathsf T},\ Y^{\mathsf T}\\
\UA,\VT & \C & A,\ A^\dagger
\end{array}
\]
For $\JO$ the transposed letters follow from reality of the
quotient and commutation with $A^\dagger$.

We will realize a commutant consisting exactly of independent
scalars on the $2m$-dimensional summand and the optional line.
In the first three rows of the theorem, every admissible witness
restricts to $cJ$ on the large summand, with $c\in\R^\times$.
Its square is $-c^2I$, excluding an involution.
For $\EE$ the normalization $S^4=I$ restricts each real scalar
to $\pm1$. Orthogonality has the same effect for $\JO,\UO$.
Thus the normalized fibers in these three cases are finite.
For the last two rows every unitary witness on the large summand
is a phase times $J$, excluding a symmetric witness. The normalized
fiber consists of one phase per summand, of real dimension
$1+\epsilon$.

\emph{Conjugation with a real coefficient.}
Choose distinct real $a_1,\ldots,a_m$ and work first in size
$2m$. For $\EE$ and $\UO$ set
\[
 X=\bigoplus_{i=1}^m(a_iI_2+J_0),\qquad
 Y_{ij}=Z\quad(1\le i,j\le m),\qquad A=X+\mathrm iY .
\]
We have $XJ=JX$ and $YJ=-JY$. Since the spectra
$\{a_i\pm\mathrm i\}$ are disjoint, a real matrix commuting
with $X$ is block diagonal with blocks $\alpha_i I_2+\beta_i J_0$.
Commuting with the diagonal blocks of $Y$ forces each $\beta_i=0$,
and its off-diagonal blocks equate all the $\alpha_i$.

\emph{The real orthogonal adjoint coefficient.}
For $\JO$ take $A=X+\mathrm iY$ with
\[
 X=\bigoplus_{i=1}^m a_i I_2,\qquad
 Y_{ii}=Z+2J_0,\qquad Y_{ij}=Z\quad(i\ne j).
\]
Now $XJ=JX^{\mathsf T}$ and $YJ=-JY^{\mathsf T}$, giving
$AJ=JA^\dagger$. A real matrix commuting with $X$ is again
block diagonal. Commutation with $Y$ and $Y^{\mathsf T}$ forces
each diagonal block to commute with $Z+2J_0$ and $Z-2J_0$,
hence with $Z$ and $J_0$. Only scalar blocks do so, and the
off-diagonal $Z$ blocks equate their scalars.

\emph{The two unitary coefficients.}
For both constructions put $H=\bigoplus_{i=1}^m a_i I_2$.
For $\UA$ take $m\ge2$ and $A=H+B$, where $B$ is skew-Hermitian
with
\[
 B_{1i}=I_2\quad(2\le i\le m),\qquad B_{11}=\mathrm iZ,\qquad
 B_{22}=J_0.
\]
Set $B_{i1}=-I_2$ for $i>1$ and set the remaining blocks to zero.
Each block satisfies $B_{ij}J_0=J_0B_{ij}^*$, so $AJ=JA^*$.
For $\VT$ take $m\ge4$ and $A=H+\mathrm iG$ with $G$ Hermitian.
Specify
\[
 G_{1i}=I_2\quad(2\le i\le m),\qquad G_{23}=J_0,\qquad
 G_{24}=\mathrm iZ .
\]
Fill the opposite blocks by Hermiticity and all other blocks
by zero. Again $G_{ij}J_0=J_0G_{ij}^*$, so
$GJ=JG^*=JG^{\mathsf T}$ and $AJ=JA^{\mathsf T}$.

In both constructions, commutation with $A,A^\dagger$ implies
commutation with $H$ and with $B$ or $G$. The distinct $a_i$
force a block diagonal matrix, and the $I_2$ blocks force all its
diagonal blocks to agree. Their common value commutes with $J_0$
and $\mathrm iZ$, hence is scalar over $\C$.

\emph{The extra line and full-dimensional attainment.}
In odd size append to $A$ a real scalar outside the spectrum
of $X$ in the real constructions or of $H$ in the unitary ones.
Commutation with $X$ or $H$ precludes mixing the line with the
large summand. This gives the required $1+\epsilon$ independent
scalars over the field in the commutant table.

For the fixed $S_0$, each admissible matrix respects the displayed
splitting by the square relations. The summand projections therefore
always lie in the indicated commutant. Our examples attain its least
possible dimension $1+\epsilon$. A nonzero maximal minor of the
linear commutator system preserves this dimension on a nonempty
relatively open subset of the fixed-witness matrix space. The
same conclusion holds for every coefficient in the orbit by real
similarity for $\EE$, real orthogonal similarity for $\JO,\UO$
and unitary similarity for $\UA,\VT$. In the last two cases the
coefficient changes by unitary congruence, preserving its transpose
sign on each summand.

Thus the pairs satisfying this rank condition have the full
dimension of the chosen type. Their matrices avoid the excluded
class, and the normalized fibers have exactly the dimensions
computed above. The fiber dimension rule in \cref{sec:parameters}
now gives equality in all five upper bounds. The constructions
apply from the indicated first sizes, and the lower bounds on
the negative-square block exclude every smaller size.
\end{proof}

The first row illustrates why the dimension of a set difference
cannot be inferred just by comparing the dimensions of its two
classes. For even $n$, both $\PP$ and its complement in $\EE$
attain $\dim_{\R}\EE$. For odd $n\ge3$, the complementary part
loses $2(h-m^2)=n-1$ parameters.

We now pass from the dimension of a family to deciding membership
for an individual matrix.

\section{Membership algorithms and numerical considerations}
\label{sec:membership-algorithms}
This section gives a pointwise decision procedure for all twenty-one
classes of \cref{def:hierarchy-classes}. The output can be recorded
in the code of \cref{sec:full-hierarchy-code}. A successful test of a
subclass certifies its ancestors in \cref{fig:hierarchy}. Conversely,
failure of a necessary condition excludes its descendants.

\subsection{An exact algebraic decision workflow}
\label{sec:complete-decision-workflow}
For rational or algebraic input the steps below are finite algebraic
decisions. With symbolic parameters one must distinguish the cases
where entries, denominators, leading coefficients or minors vanish.
\Cref{fig:membership-workflow} shows where a test can stop.
The transpose coordinate survives both early exits. Once $A\in\GG$,
a nonreal eigenvalue stops only the main sequence.

% Included in the exact decision workflow, before the numbered tests.
\begin{figure}[!htbp]
\centering
\definecolor{flowReal}{HTML}{85520E}
\definecolor{flowAnti}{HTML}{7C3C61}
\begin{tikzpicture}[
  x=1cm,y=1cm,font=\small,
  box/.style={draw=inkblue!64,fill=softblue!55,rounded corners=3pt,
              line width=.55pt},
  flow/.style={draw=inkblue,line width=.65pt,-{Stealth[length=4.4pt]}},
  wire/.style={draw=inkblue,line width=.65pt},
  exit/.style={draw=eulerPTO,fill=eulerPT!6,rounded corners=3pt,
               line width=.55pt},
  outcome/.style={font=\footnotesize\bfseries,text=inkblue,inner sep=1.7pt},
  title/.style={font=\small\bfseries,text=inkblue,inner sep=0pt},
  test/.style={anchor=west,inner sep=0pt},
  lane/.style={inner sep=0pt,font=\small,anchor=north,align=center}]
% The common input and the transpose branch are independent of the spectrum.
\path[box] (-7.60,0) rectangle (7.60,-.93);
\node[title,anchor=west] at (-7.30,-.465) {Input \(A=X+\mathrm iY\)};
\node at (1.80,-.465)
  {\(\HH\colon A=A^\dagger\qquad
     \CSym\colon A=A^{\mathsf T}\qquad \RSym=\HH\cap\CSym\)};
\draw[flow] (-2.85,-.93) -- (-2.85,-1.34);
\path[box] (-7.60,-1.34) rectangle (7.60,-2.65);
\node[title,anchor=west] at (-7.30,-1.76) {Transpose \(v\)};
\node[test] at (-7.30,-2.24) {\(B=A^{\mathsf T}\)};
\node[test] at (-3.88,-1.76)
  {Test \(\VT\) over \(\C\). If it holds, test both \(\VS\) and \(\VO\).};
\node[test] at (-3.88,-2.24)
  {\(\VS\) uses symmetric \(Z\) over \(\C\), and \(\VO\) uses real \(Z\).};
\draw[flow] (-2.85,-2.65) -- (-2.85,-3.08);
% The two exits retain the transpose coordinate.
\foreach \y/\name/\question/\outside in {
  3.54/{\CC}/{Is \(\chi_A\) real?}/{M_n(\C)\setminus\CC},
  4.99/{\GG}/{Do \(L_0,L_1\) have equal rank?\quad\eqref{eq:rank-antilinear}}/{\CC\setminus\GG}}{
  \path[box] (-7.60,{-\y+.46}) rectangle (1.90,{-\y-.46});
  \node[title,anchor=west] at (-7.30,-\y) {\(\name\)};
  \node[test] at (-6.44,-\y) {\question};
  \path[exit] (3.63,{-\y+.46}) rectangle (7.60,{-\y-.46});
  \node at (5.615,-\y) {\(\bigl(\outside\mid v\bigr)\)};
  \draw[flow,draw=eulerPTO] (1.90,-\y) -- node[outcome,above,text=eulerPTO] {No} (3.63,-\y);
}
\draw[flow] (-2.85,-4.00) -- node[outcome,right] {Yes} (-2.85,-4.53);
\draw[wire] (-2.85,-5.45) -- node[outcome,right] {Yes} (-2.85,-6.00);
\draw[wire] (-5.76,-6.00) -- (5.76,-6.00);
\node[outcome,anchor=east] at (5.76,-5.71) {Run all four columns};
% Each column contributes one coordinate to the answer.
\foreach \x/\col/\heading in {
  -5.76/eulerR/{Main sequence},
  -1.92/flowReal/{Real conjugation},
   1.92/eulerJ/{Adjoint},
   5.76/flowAnti/{Antiunitary}}{
  \draw[flow] (\x,-6.00) -- (\x,-6.40);
  \path[fill=\col!5,draw=\col!85!black,rounded corners=3pt,line width=.55pt]
     ({\x-1.84},-6.40) rectangle ({\x+1.84},-9.98);
  \node[title,text=\col!74!black] at (\x,-6.80) {\heading};
  \draw[draw=\col!55,line width=.45pt] ({\x-1.64},-7.16) -- ({\x+1.64},-7.16);
  \draw[wire] (\x,-9.98) -- (\x,-10.37);
}
\node[lane] at (-5.76,-7.34) {
  \(R_A=q_A(A)\)\\[4pt]
  \(\begin{array}{@{}l@{\quad}l@{}}
     \RR    & \MM(A)\succeq0\\
     \Nzero & AR_A=0\\
     \QQ    & R_A=0\\
     \QD    & \text{cycle test}
  \end{array}\)};
\node[lane] at (-1.92,-7.34) {
  \(AS=SA^*,\ S\) real\\[4pt]
  \(\begin{array}{@{}l@{\quad}l@{}}
     \EE  & \det S\ne0\\
     \PP  & S^2=I\\
     \PTO & S^2=I,\\
          & S=S^{\mathsf T}
  \end{array}\)};
\node[lane] at (1.92,-7.34) {
  \(B=A^\dagger\)\\[4pt]
  \(\begin{array}{@{}l@{\quad}l@{}}
     \JJ & \text{complex}\\
     \JO & \text{real}\\
     \JS & \text{real}\\
         & \text{symmetric}
  \end{array}\)};
\node[lane] at (5.76,-7.34) {
  \(B=A^*\)\\[4pt]
  \(\begin{array}{@{}l@{\quad}l@{}}
     \UA & \text{complex}\\
     \US & \text{complex}\\
         & \text{symmetric}\\
     \UO & \text{real}
  \end{array}\)};
\draw[wire] (-5.76,-10.37) -- (5.76,-10.37);
\draw[flow] (0,-10.37) -- (0,-10.78);
\path[box,fill=softblue] (-7.60,-10.78) rectangle (7.60,-11.70);
\node at (0,-11.24) {\textbf{Inside \(\GG\)}\qquad
  Record \((s,e,j,u\mid v)\) and combine the requested tests.};
\end{tikzpicture}
\caption[Decision procedure for the twenty-one classes]{%
Decision procedure for the twenty-one classes. For each target \(B\),
solve \(AZ=ZB\) and \(A^\dagger Z=ZB^\dagger\) together as in
\eqref{eq:matched-linear}. Require full rank and the indicated restrictions on \(Z\).
The witness may vary by test. For \(\JS\),
\cref{lem:adjoint-real-sign} allows the real symmetric restriction.
Stop the main sequence at the first failure and continue the other
columns. For \(\QD\) check all three conditions of \cref{thm:QD-cycles}.
Test both arms of each diamond whenever its parent succeeds.}
\label{fig:membership-workflow}
\end{figure}

\begin{enumerate}
\item \emph{Record the three entrywise conditions.}
Test $A=A^\dagger$ for $\HH$, $A=A^{\mathsf T}$ for $\CSym$, and
$A=A^*=A^{\mathsf T}$ for $\RSym$. If the Hermitian test succeeds,
assign $s=6$ when $A=A^{\mathsf T}$ and $s=5$ otherwise.
Form $X,Y$ by \eqref{eq:real-imag}.

\item \emph{Decide the transpose branch independently of the spectrum.}
Use $B=A^{\mathsf T}$ in \eqref{eq:matched-linear}. Solve first over
$\C$ for $\VT$, then restrict to the symmetric subspace for $\VS$
and to the real subspace for $\VO$. In each case apply the rank rule
of \cref{prop:matched-ascent}. If $\CSym$ holds, $I$ certifies all
three. If $\VT$ fails, both refinements fail. The reversal tests
\eqref{eq:VT-trace} and \eqref{eq:VO-trace} give alternatives for
$\VT$ and $\VO$, respectively.

\item \emph{Decide coefficient reality and pseudo-Hermiticity.}
Compute $s_1,\ldots,s_n$ and $\chi_A$ by Newton identities. Reality of
the coefficients decides $\CC$. If it fails, the four transpose classes
are the only possible memberships. Within $\CC$ use
\cref{thm:rank-antilinear} for $\GG$. This step is automatic through
size three. Failure of $\GG$ rules out its entire lower hierarchy,
including all three branches descending from it. In particular
$\mathrm i I$ belongs to all four transpose classes even though it
fails $\CC$.

\item \emph{Complete the main sequence.}
Use \eqref{eq:real-spectrum-test} to decide $\RR$. When it holds, form
$q_A=\chi_A/\gcd(\chi_A,\chi_A')$ once and evaluate $R_A=q_A(A)$.
By \eqref{eq:successive-residual-tests}, $AR_A=0$ decides $\Nzero$
and $R_A=0$ decides $\QQ$. The rank comparisons in
\eqref{eq:Nzero-trace-test} and \eqref{eq:Q-trace-test} give a
gcd-free alternative.
For $\QD$ apply the support, ratio and cycle conditions of
\cref{thm:QD-cycles}. If only $\QD$ is wanted, start directly with its
graph. A successful construction of $D$ already proves membership in
$\QQ$ and $\RR$. Failure of spectral reality alone leaves the three
branches below $\GG$ to be tested.

\item \emph{Decide the nine classes on the branches below $\GG$.}
Each row uses its own witness. For the rank tests in the table,
full rank means that the indicated solution space contains a
matrix of rank $n$, as in \cref{thm:matched-polar}.
\begin{center}\small
\begin{tabularx}{\linewidth}{@{}l>{\raggedright\arraybackslash}X@{}}
\toprule Class & Exact condition\\\midrule
\multicolumn{2}{@{}l}{\emph{Real conjugation branch}}\\
$\EE$ & The determinant in \eqref{eq:ER-determinant-test} is not
identically zero on the real solutions of $XS=SX$, $YS=-SY$.\\
$\PP$ & A real solution of those two equations satisfies $S^2=I$.\\
$\PTO$ & The real symmetric solutions of $AZ=ZA^*$ attain full rank.\\
\midrule
\multicolumn{2}{@{}l}{\emph{Adjoint branch with $B=A^\dagger$ in \eqref{eq:matched-linear}}}\\
$\mathcal J$ & Full rank over $\C$, equivalently the Hermitian
involution of \cref{prop:unitary-adjoint-J}.\\
$\JO$ & Full rank with real $Z$.\\
$\JS$ & Full rank with real symmetric $Z$.\\
\midrule
\multicolumn{2}{@{}l}{\emph{Antiunitary branch with $B=A^*$ in \eqref{eq:matched-linear}}}\\
$\UA$ & Full rank over $\C$.\\
$\US$ & Full rank with complex symmetric $Z$,
equivalently \eqref{eq:UAp-finite-predicate}.\\
$\UO$ & Full rank with real $Z$.\\
\bottomrule
\end{tabularx}
\end{center}
For $\EE$ one may instead impose $u\det S=1$ with real $u$.
The $\PP$ equations form a real polynomial feasibility problem and
can be decided by real quantifier elimination. For distinct real
eigenvalues of $X$, use \cref{thm:bipartite}. When $X$ is also
symmetric, \cref{thm:odd-exact} gives the optimal length for a test
using only traces of odd words. For $\mathcal J,\JO,\UA,\UO$
one may also use \eqref{eq:search-J-trace}, \eqref{eq:search-JO-trace},
\eqref{eq:UA-trace} and \eqref{eq:UO-trace}, respectively.
The $\UA$ trace condition by itself does not decide $\US$.

\item \emph{Form the requested intersections.}
Conjoin the required predicates and negate those whose complements
are requested. Keep witnesses independent unless a common witness is
part of the question. For instance, $\EE\cap\UA$ allows two witnesses,
whereas $\UO$ requires a single one with both properties.
\end{enumerate}
To encode the result inside $\GG$, record the deepest successful
test in each of $s,e,j$. Use $u=0$ if $\UA$ fails and $u=1$ if
only the parent succeeds. Otherwise frame the two according to
the successful $\US,\UO$ tests. Outside $\GG$ replace all four
slots by $\CC\setminus\GG$ or $M_n(\C)\setminus\CC$ as appropriate.
In either case keep the transpose result. Write $v=\varnothing$ if
$\VT$ fails, $v=3$ if $A^{\mathsf T}=A$, and otherwise $1$ or the
appropriate framed $2$ according to $\VS,\VO$.
\FloatBarrier

\subsection{Numerical cost and conditioning}
These algebraic equivalences do not imply computational equivalence to
Schur decomposition. Standard dense Schur methods usually cost order
$n^3$ operations and use unitary transformations; they are the normal
starting point for floating-point eigenvalue work \cite{LAPACK}.
Successively forming $O(n)$ dense matrix powers costs order $n^4$ with
ordinary multiplication. Constructing power Gram matrices can also cost
order $n^4$. Specialized characteristic-polynomial algorithms can improve
on naive trace implementations; \cite{Ipsen} compares such methods.

The $L_a$ matrices have order $n^2$, so a naive dense rank factorization of
them costs order $n^6$ and needs order $n^4$ storage. Converting those ranks
to traces is an algebraic certificate, not an efficient numerical recipe.
Checking all principal minors is likewise a finite characterization, not
the preferred way to check a large positive semidefinite matrix.
The $\EE$ certificate solves a real linear system and then tests
invertibility in its solution space; it does not require the quadratic
involution search of $\PP$, but its symbolic determinant identity
test is not being advertised as a uniformly efficient floating-point method.

The diagonal test takes $O(n^2)$ entry checks and arithmetic operations
on dense input. A spanning forest avoids enumerating cycles, although
a long product of ratios can amplify roundoff. For $\Nzero$, once
$q_A(A)$ is available, only one further multiplication is needed.
Near zero a small $Aq_A(A)$ can conceal a defect at a small nonzero
eigenvalue.

The system \eqref{eq:matched-linear} has at most $n^2$ unknowns over
the field of its row and
$O(n^2)$ scalar equations. After elimination, at most $n$ rank updates
scan a basis of at most $n^2$ solutions, with at most $n$ trial
scalars per update. This is polynomial in arithmetic operations for
these spaces. It is neither a bit-complexity bound nor a stability
guarantee. A small singular value can change a numerical kernel
decision. Failure of a single trial or a random search cannot certify
a negative answer. The stopping condition in \cref{prop:matched-ascent}
is an exact certificate.

Power growth, cancellation in Newton identities, nearly singular Hankel
matrices, polynomial gcds, and exact-rank decisions are all sensitive to
rounding. A small computed residual in $q_A(A)$ is not by itself proof of
exact diagonalizability. Exact repeated roots and exact Jordan structure
cannot generally be certified from uncertain floating-point data.

\begin{example}[An intrinsic instability, not just an algorithmic problem]
For real $\varepsilon$,
\begin{equation}
 A_\varepsilon=\begin{pmatrix}0&1\\\varepsilon&0\end{pmatrix},\qquad
 \lambda_\pm=\pm\sqrt\varepsilon.
\end{equation}
For $\varepsilon>0$ the spectrum is real and simple; at zero it is real but
defective; for $\varepsilon<0$ it is a nonreal pair. Arbitrarily small
perturbations can change the answer to either reality or diagonalizability.
Schur backward stability does not remove this conditioning of the problem.
\end{example}

\subsection{What can be decided without computing eigenvalues?}
The trace, gcd, and rank criteria avoid explicit root or eigenvector
computations in exact arithmetic. They are particularly useful for
deriving symbolic parameter regions. This is not a claim that deciding
every property is cheaper or more robust than numerical spectral analysis.
Nor does it mean that a criterion introducing an unknown metric or unknown
polynomial coefficients has eliminated all feasibility searches.

The tests above concern one matrix. Before we compare the classes
as sets, we determine which of these conditions can be lost in the
limit at fixed size.

% Included by 02_classification.tex. All closures are Euclidean.
\section{Euclidean closures of the twenty-one classes}
\label{sec:class-closures}

Which symmetries must a matrix retain if it can be approximated
arbitrarily closely by matrices with that symmetry? We keep the
size $n$, the coordinate conjugation and the Euclidean inner product
fixed. Throughout this section
\[
 \overline{\mathcal A}
   =\{A:\ \exists A_\nu\in\mathcal A,\ 
         \|A_\nu-A\|_{\mathrm F}\longrightarrow0\},\qquad
 L(\mathcal A)=\overline{\mathcal A}\setminus\mathcal A .
\]
Thus $L(\mathcal A)$ consists only of points added by closure.
The ambient topological boundary can also contain points of the
class itself. The witness may vary along the approximating sequence.
Real similarity acts on $X=\operatorname{Re}A$ and
$Y=\operatorname{Im}A$ simultaneously.

\begin{theorem}[Closure classification]\label{thm:closure-list}
The table gives the closure in $M_n(\C)$ of every class in
\cref{def:hierarchy-classes}. The first five rows list fifteen
classes which are closed in every size. In the last six rows the
final column gives the first size where closure enlarges the class.
It enlarges the class in every subsequent size.
\par\smallskip
{\normalfont\small
\begin{tabularx}{\linewidth}{@{}l>{\raggedright\arraybackslash}Xc@{}}
\toprule
Class or group & Euclidean closure of each class & First change\\
\midrule
$\CC,\RR$ & Each class itself & ---\\
$\HH,\RSym,\CSym$ & Each class itself & ---\\
$\PTO$ & The class itself & ---\\
$\mathcal J,\JO,\JS$ & Each class itself & ---\\
$\UA,\US,\UO,\VT,\VS,\VO$ & Each class itself & ---\\
\midrule
$\GG$ & $\CC$ & $4$\\
$\Nzero$ & $\RR$ & $2$\\
$\QQ$ & $\RR$ & $2$\\
$\QD$ & Each strongly connected diagonal block belongs to
$\QD$, by \cref{thm:closure-diag}. & $2$\\
$\PP$ & Upper triangular blocks paired as in \cref{thm:closure-flag}. & $2$\\
$\EE$ & Union over the normalized real witness types in
\cref{thm:closure-real}. The finite polynomial test
\eqref{eq:closure-coeff} includes mixed types. & $2$\\
\bottomrule
\end{tabularx}\par}
\end{theorem}

\begin{proof}
The coefficients of $\chi_A$ are continuous. Hence $\CC$ is closed.
For $\RR$, any nonreal root of a limiting polynomial would lie in a
small disc disjoint from the real axis with no roots on its boundary.
Continuity of the roots as a multiset would force roots in that disc
for all sufficiently late polynomials. Thus $\RR$ is closed.
The three symmetry conditions defining $\HH,\RSym,\CSym$ are
real linear equalities.

In each of the ten other closed cases the defining witnesses lie in
$U(n)$ or $O(n)$, possibly subject to the closed conditions of
symmetry or involutivity. Along any convergent sequence of inputs,
choose a witness for each term. Compactness gives a convergent
subsequence of witnesses. Passing to the limit in the matrix
equation and in the witness constraints proves membership.
This argument uses the existential witness quantifier separately
for each class.

For $A\in\CC$ write $A=UTU^\dagger$ in complex Schur form.
Leave the strictly upper part of $T$ unchanged. Move each real
diagonal entry slightly along the real axis. Pair the occurrences
of every nonreal eigenvalue with those of its conjugate and give
both entries of a pair the same small real shift. We can take all
new diagonal entries distinct, by using different shifts within
each repeated cluster and keeping originally different clusters
separated. The perturbed matrices have simple spectrum with a real
characteristic polynomial. They belong to $\GG$ by
\cref{thm:antilinear} and converge to $A$. If $A\in\RR$ the same
construction gives simple real spectrum, hence membership in
$\QQ$ by \cref{thm:quasi}. Since $\QQ\subseteq\Nzero\subseteq\RR$,
\[
 \boxed{\overline{\GG}=\CC,\qquad
        \overline{\QQ}=\overline{\Nzero}=\RR.}
\]
A nonreal conjugate pair with different Jordan partitions requires
at least two occurrences of each root. The example
$J_2(\mathrm i)\oplus(-\mathrm i)I_2$ in \cref{ex:mismatch}
attains size four. The real block $J_2(1)$ lies outside both
$\Nzero$ and $\QQ$ by \cref{prop:Nzero-jordan}. Appending real
scalar blocks preserves the two obstructions.

The remaining descriptions are proved in the theorems cited in
the table. For strictness, $E_{12}$ is a limit of
$E_{12}+\epsilon E_{21}$ in $\QD$ for $\epsilon>0$ but has
one-sided support. The family \eqref{eq:parity-trace-limit} lies
in $\PP\subseteq\EE$ for $t\ne0$ and converges to a matrix outside
$\EE$. Both examples allow zero extensions. At size one the six
classes in question are just the real scalars.
\end{proof}

\subsection{Diagonal metrics and one-sided limits}
\label{sec:closure-diag}
Use the directed graph of $A$ in the original basis. There is an
arrow $i\to j$ if $i\ne j$ and $a_{ij}\ne0$. Partition the vertices
into strongly connected components, meaning maximal sets in which
each vertex can reach every other by directed paths. Singletons
are allowed. Collapsing the components leaves an acyclic graph,
so they can be placed in an order in which all intercomponent
arrows point forward.

\begin{theorem}[A support test for the closure of the diagonal-metric class]
\label{thm:closure-diag}
The following conditions are equivalent.
\begin{enumerate}[label=(\roman*)]
\item $A\in\overline{\QD}$.
\item For each strongly connected component $I$, the principal
matrix $A[I,I]$ belongs to $\QD$ in its own size.
\item The diagonal is real, $a_{ij}a_{ji}\in[0,\infty)$ for
$i\ne j$, and for every simple directed cycle
$i_0,i_1,\ldots,i_l=i_0$,
\begin{equation}
 \prod_{k=0}^{l-1} a_{i_k i_{k+1}}
   =\left(\prod_{k=0}^{l-1} a_{i_{k+1} i_k}\right)^* .
 \label{eq:closure-cycles}
\end{equation}
\end{enumerate}
Thus after simultaneous permutation of rows and columns the
diagonal blocks must admit positive diagonal metrics, and all
strictly upper blocks are free.
\end{theorem}

\begin{proof}
For $A\in\QD$ let $d_i>0$ be its diagonal weights. The equations
$d_i a_{ij}=d_j a_{ji}^*$ give a real diagonal,
$a_{ij}a_{ji}=(d_j/d_i)|a_{ji}|^2\geq0$, and the product identity
by cancellation of the weights. The identity holds for every
cycle of indices, including products with zero entries. All these
conditions pass to limits, proving (i)$\Rightarrow$(iii).

For (iii)$\Rightarrow$(ii), every internal arrow lies on a simple
directed cycle, by taking a shortest return path. The left side of
\eqref{eq:closure-cycles} is nonzero on that cycle. Hence every
reverse arrow is present, and the paired entry products are
strictly positive. The ratios $a_{ij}/a_{ji}^*$ have product one
on each cycle. Apply \cref{thm:QD-cycles} within each component,
using the real diagonal condition for singletons.

For (ii)$\Rightarrow$(i), order the components as above and write
$A=(A_{ij})_{i,j=1}^c$ in blocks. Choose diagonal $D_i>0$ with
$D_i A_{ii}=A_{ii}^\dagger D_i$. For $0<\epsilon<1$ set
\begin{equation}
 \begin{gathered}
 D(\epsilon)=\diag(D_1,\epsilon^{-1}D_2,\ldots,
                            \epsilon^{1-c}D_c),\\
 A_{ij}(\epsilon)=A_{ij}\quad(i\leq j),\qquad
 A_{ji}(\epsilon)=\epsilon^{j-i}D_j^{-1}A_{ij}^\dagger D_i
                              \quad(i<j).
 \end{gathered}
 \label{eq:closure-diag-path}
\end{equation}
The lower blocks tend to zero. For $i<j$ one has
$A_{ji}(\epsilon)^\dagger\epsilon^{1-j}D_j
=\epsilon^{1-i}D_i A_{ij}$, which is the required metric equation.
Thus $A(\epsilon)\in\QD$ and $A(\epsilon)\to A$. Permuting back
preserves diagonality of the metric.
\end{proof}

For example, a one-way coupling between different components
can persist when their relative metric weights diverge. A one-way
edge on a directed cycle cannot persist. This is why just allowing
zero products in the two-entry test does not suffice.

\subsection{Real parities and real witnesses of fixed square}
\label{sec:closure-flag}
For $\sigma\in\{+1,-1\}$ define, locally in this section,
\[
 \mathcal F_\sigma(n)
 =\{A:\ \exists S\in M_n(\R),\ AS=SA^*,\ S^2=\sigma I\}.
\]
Thus $\mathcal F_+(n)=\PP$, whereas
$\mathcal F_-(n)$ requires even size. The zero-dimensional block
is allowed for either sign. Since $S$ is real, these sets and
their closures are invariant under real similarity.

\begin{theorem}[Paired blocks for a fixed square]
\label{thm:closure-flag}
A matrix belongs to $\overline{\mathcal F_\sigma(n)}$ exactly when
a real change of basis makes it block upper triangular with ordered
diagonal blocks
\begin{equation}
 \boxed{\quad B_1,\ldots,B_l,\ C,\ B_l^*,\ldots,B_1^* .\quad}
 \label{eq:closure-flag}
\end{equation}
The $B_i$ are arbitrary complex matrices of sizes $d_i>0$.
The central block $C$ has size $m=n-2\sum_i d_i$ and belongs to
$\mathcal F_\sigma(m)$. It may be absent. The strictly upper
blocks are arbitrary, and $l=0$ is allowed. The stars denote
entrywise conjugation.

For a parity of prescribed signature $(p,q)$ the same criterion
holds with $a=\sum_i d_i\leq\min(p,q)$ and a central parity of
signature $(p-a,q-a)$.
\end{theorem}

\begin{proof}
\emph{Polar factors of a real witness.}
Write $S=O\exp H$ with $O$ real orthogonal and $H$ real symmetric,
using the logarithm of the positive factor in the polar decomposition.
The equation $S^{-1}=\sigma S$ gives two polar decompositions of
the same matrix,
\[
 O^{\mathsf T}\exp(-OHO^{\mathsf T})=\sigma O\exp H .
\]
Uniqueness and the real symmetric logarithm give
\begin{equation}
 O^{\mathsf T}=\sigma O,\qquad O^2=\sigma I,\qquad OH=-HO.
 \label{eq:closure-polar}
\end{equation}
Thus $O$ maps each eigenspace of $H$ isometrically onto the
opposite eigenspace. Choose orthonormal bases on the negative
eigenspaces and transport them by $O$ to the positive ones.
On the zero eigenspace use an orthonormal eigenbasis for
$\sigma=+1$. For $\sigma=-1$ use orthogonal pairs $v,Ov$,
since $O^{\mathsf T}=-O$ and each such plane reduces $O$.
In order of increasing eigenvalues $h_i$ of $H$ we have
\[
 S e_i=s_i\exp(h_i)e_{\pi(i)},\quad
 \pi^2=1,\quad h_{\pi(i)}=-h_i,\quad s_i=\pm1,\quad
 s_i s_{\pi(i)}=\sigma .
\]

\emph{Necessity.}
Let $A_\nu\to A$ and choose such bases for the witnesses $S_\nu$.
By compactness pass to a subsequence on which the orthogonal bases
converge, and keep the permutation and signs fixed. Write
$a_{ij}^{(\nu)}$ for the entries in these moving bases. They converge
to the entries of $A$ in the limiting real basis. The equation
$A_\nu S_\nu=S_\nu A_\nu^*$ reads
\begin{equation}
 a_{\pi(i),\pi(j)}^{(\nu)}
   =s_i s_j \exp(h_i^{(\nu)}-h_j^{(\nu)})
          (a_{ij}^{(\nu)})^* .
 \label{eq:closure-entry}
\end{equation}
Take a further subsequence so each adjacent gap
$h_{i+1}^{(\nu)}-h_i^{(\nu)}$ has a limit in $[0,+\infty]$.
Separate successive groups precisely at the gaps tending to infinity.
Within a group all differences remain bounded. The map $\pi$
reverses the order of the groups and pairs groups of equal size.
There is at most one group paired with itself. On that group
$h_i^{(\nu)}$ is bounded since the group also contains
$-h_i^{(\nu)}$.

If $i$ lies in a later group than $j$, the exponential in
\eqref{eq:closure-entry} tends to infinity. Boundedness of the
left side forces $a_{ij}^{(\nu)}\to0$. Thus the limiting matrix
is block upper triangular. For a group $I$ in the first half
and its partner $I'$, fix $i_0\in I$ and consider
\[
 T_\nu=\exp(-h_{i_0}^{(\nu)})\,S_\nu|_I:I\longrightarrow I'.
\]
Here $I,I'$ also denote their coordinate subspaces. These maps
converge to a real invertible $T$, since the rescaled nonzero
entries are signed exponentials of convergent finite differences.
The diagonal block equation gives $A_{I'I'}T=T A_{II}^*$
in the limit. A real basis change on $I'$ therefore gives the
corresponding block in \eqref{eq:closure-flag}. On the central
group the witnesses themselves converge after a subsequence
and retain their square and intertwining equation.
For $\sigma=+1$ each paired group contributes equally many
$+1$ and $-1$ eigenvalues since the two groups are exchanged.
The remaining signature is preserved at the center by continuity
of the trace of the involution.

\emph{Sufficiency and an explicit approximation.}
Work in the real basis of \eqref{eq:closure-flag}. Write $A=D+U$
with $D$ block diagonal and $U$ strictly block upper triangular.
Choose a real $S_0$ that sends the first member of each pair to
the second by $I$ and the second back by $\sigma I$. On the
center use its given witness. Then $S_0^2=\sigma I$ and
$S_0D^*S_0^{-1}=D$. Index the blocks in order, with $i'$ the
opposite of $i$. Choose strictly increasing real numbers
$\lambda_i$ with $\lambda_{i'}=-\lambda_i$, including zero
for a center. Set
\[
 S_t=S_0\diag\bigl(\exp(t\lambda_i)I_i\bigr),\qquad
 \Phi_t(Z)=S_t Z^*S_t^{-1},\qquad
 A_t=D+U+\Phi_t(U).
\]
Then $S_t^2=\sigma I$ and $\Phi_t^2$ is the identity because
$S_t$ is real and its square is scalar. Also $\Phi_t(D)=D$,
so $\Phi_t(A_t)=A_t$. The block $U_{ij}$, $i<j$, contributes
to block $(i',j')$ of $\Phi_t(U)$ with factor
$\exp(t(\lambda_i-\lambda_j))$, times fixed invertible left
and right transformations of $U_{ij}^*$. This tends to zero
as $t\to+\infty$. Hence $A_t\to A$. Each exchanged pair has
the required balanced signature for $\sigma=+1$. Undoing the
fixed real similarity completes the construction.
\end{proof}

Equivalently, the initial sums of blocks form a flag of real
subspaces invariant under both $X$ and $Y$, where
$A=X+\mathrm iY$. The pairs of induced maps on opposite
successive quotients agree up to real similarity after changing
$Y$ to $-Y$ on one side. The middle quotient carries the specified
square. This is a finite test over the possible block sizes,
using a real invertible basis matrix and the equations for the
central block. In particular, if $X,Y$ have no common nonzero
proper real invariant subspace, closure adds no point of either
fixed-square type at this pair.

\begin{example}[A limit can lose even complex antilinear symmetry]
\label{ex:closure-mismatch}
Put $D_t=\diag(1,t)$ for $t>0$ and let $N=E_{12}$ in size two.
Then
\[
 A_t=(\mathrm i I_2+N)\oplus(-\mathrm i I_2+tN),\qquad
 \mathcal P_t=\begin{pmatrix}0&D_t\\D_t^{-1}&0\end{pmatrix}.
\]
Since $ND_t=tD_tN$, we have $\mathcal P_t^2=I$ and
$A_t\mathcal P_t=\mathcal P_t A_t^*$. Yet the limit at zero is
the example in \cref{ex:mismatch}, outside $\GG$. Thus the closures
of $\PP$ and $\EE$ must be taken in the stated ambient space.
From size four they need not stay inside $\GG$.
\end{example}

\subsection{Real invertible witnesses and mixed squares}
\label{sec:closure-mixed}
The real normalization in \cref{prop:ER-normal-form} makes the
number of types finite. For $p+q+2m=n$ put
\begin{equation}
 \begin{aligned}
 S_\alpha&=\diag(I_p,-I_q,\mathfrak J_m),\qquad
             \alpha=(p,q,m),\\
 \mathcal L_\alpha&=\{C\in M_n(\C): C S_\alpha=S_\alpha C^*\},\\
 \mathcal E_\alpha&=\{R C R^{-1}:C\in\mathcal L_\alpha,\ 
                                        R\in\GL(n,\R)\}.
 \end{aligned}
 \label{eq:closure-types}
\end{equation}
Then $\EE=\bigcup_\alpha\mathcal E_\alpha$. The pure types
$m=0$ and $p+q=0$ are covered by \cref{thm:closure-flag}, with
the specified signature in the first case.
In a mixed type the square has both signs. For
$\Phi(Z)=S Z^* S^{-1}$ with $S$ real we have
$\Phi^2(Z)=S^2 Z S^{-2}$. Thus the reflected-block construction
in the preceding proof needs extra conditions when $S^2$ is
not scalar.

\paragraph{The coupling between the two signs.}
In orthonormal coordinates adapted to the $+1$ eigenspace of
$S^2$ and its orthogonal complement, the $-1$ eigenspace is a
graph $\{(Hv,v)\}$ for a real rectangular $H$. Both real letters
preserve both eigenspaces of $S^2$. For $G=X,Y$ this gives
\begin{equation}
 G=\begin{pmatrix}I&H\\0&I\end{pmatrix}
   \begin{pmatrix}G_+&0\\0&G_-\end{pmatrix}
   \begin{pmatrix}I&-H\\0&I\end{pmatrix}
  =\begin{pmatrix}G_+&HG_--G_+H\\0&G_-\end{pmatrix}.
 \label{eq:closure-graph}
\end{equation}
The two letters use the \emph{same} $H$. The diagonal pairs
admit the respective squares. Although the orthonormal bases
can converge along a subsequence, $H$ can diverge. Treating
the two upper blocks as independent can therefore admit spurious limits.

\begin{example}[Why a mixed center cannot be inserted freely]
\label{ex:closure-obstruction}
Use the order of block sizes $1,1,2,1$, with $J_0$ and
$D=\diag(1,-1)$ from \cref{ex:negative-square}. Set
\[
 X=\diag(0,1,J_0,0),\qquad
 Y=\begin{pmatrix}
 0&1&(1\ \ 0)&0\\
 0&0&0&0\\
 0&0&D&0\\
 0&0&0&0
 \end{pmatrix},\qquad A=X+\mathrm iY.
\]
The two outer zero blocks are paired and the central block
$[1]\oplus(J_0+\mathrm iD)$ belongs to $\EE$. Nevertheless
$A\notin\overline{\EE}$.

Indeed, for every sufficiently close real pair $X',Y'$ the
spectral groups of $X'$ near $0,1,\{\mathrm i,-\mathrm i\}$
define real subspaces $V_0,V_1,W$ of dimensions $2,1,2$.
The spectral projections $P_0,P_1,P_W$ are continuous at $X$.
For example, integrate $(zI-X')^{-1}/(2\pi\mathrm i)$ around
small separating circles, adding the two conjugate projections
for $W$. The integrands converge uniformly on the circles,
and the traces of these projections are locally constant integers.
Each projection is real by conjugation symmetry and commutes
with every real matrix commuting with $X'$. At the given pair
all three maps
\[
 P_W Y' P_W,\qquad P_0 Y' P_1,\qquad P_0 Y' P_W
\]
are nonzero, so they remain nonzero nearby.

Suppose such a nearby pair had a normalized witness $S^4=I$.
On the real line $V_1$ its square is $+I$. On $W$ the real
matrix $X'|_W$ has no real eigenline. Hence $S^2|_W$ cannot have
both signs, and a commuting involution there could only be
$\pm I$. The latter would contradict anticommutation with the
nonzero compression $P_WY'P_W$. Thus $S^2|_W=-I$. Now $Y'$
commutes with $S^2$, so the two nonzero incoming maps to $V_0$
force both signs there. A negative-square subspace is even
dimensional, forcing $\dim V_0\geq 1+2$, a contradiction.
This excludes a whole neighborhood.
\end{example}

\begin{theorem}[Closure test for every real invertible witness type]
\label{thm:closure-real}
Fix $\alpha$ in \eqref{eq:closure-types}. Choose a real basis
$C_1,\ldots,C_b$ of $\mathcal L_\alpha$, where
$b=(p+q)^2+4m^2$ by \eqref{eq:ER-explicit-block-form}.
Use $k=n^2+b+1$ real variables $z=(R,u,c)$, with
$R\in M_n(\R)$, $u\in\R^b$, $c\in\R$, and define
\begin{equation}
 \begin{aligned}
 h(z)&=c\det R,&
 F(z)&=R\left(\sum_{\nu=1}^b u_\nu C_\nu\right)\operatorname{adj}R,\\
 r&=n+1,&
 D_\alpha&=\left\lfloor r(2r+1)^k/2\right\rfloor .
 \end{aligned}
 \label{eq:closure-polys}
\end{equation}
Here $\operatorname{adj}$ is the classical adjugate. Both
polynomials are homogeneous of degree $r$, reading the entries
of $F$ in real and imaginary parts.

Then $\overline{\EE}=\bigcup_\alpha\overline{\mathcal E_\alpha}$.
For each type the following tests for
$A\in\overline{\mathcal E_\alpha}$ are equivalent.
\begin{enumerate}[label=(\roman*)]
\item There is no $\rho>0$ for which the real homogeneous polynomial
\begin{equation}
 \|F(z)-h(z)A\|_{\mathrm F}^2-\rho h(z)^2
 \label{eq:closure-separate}
\end{equation}
is nonnegative for all real $z$.
\item For some integer $0\leq l\leq D_\alpha$ and real vectors
$z_0,\ldots,z_l\in\R^k$, put $Z(s)=\sum_{j=0}^l z_j s^j$.
Writing $[s^i]$ for coefficient extraction, the following
finite conditions hold.
\begin{equation}
 \boxed{\begin{aligned}
 {}[s^i]h(Z(s))&=0 &&(0\leq i<l),\\
 {}[s^l]h(Z(s))&\ne0,\\
 {}[s^i]\bigl(F(Z(s))-h(Z(s))A\bigr)&=0 &&(0\leq i\leq l).
 \end{aligned}}
 \label{eq:closure-coeff}
\end{equation}
\end{enumerate}
A successful coefficient test gives an explicit approximating
family $A_s=F(Z(s))/h(Z(s))$ for small positive $s$.
The bound $D_\alpha$ makes the search finite in degree.
It is much too large to recommend for routine numerical use.
\end{theorem}

\begin{proof}[Proof of the reduction to homogeneous polynomials]
The closure of a finite union is the union of the closures.
When $h\ne0$ the quotient is precisely $R(\sum u_\nu C_\nu/c)R^{-1}$, and all matrices of
the type occur, by setting $c=1$. For $h\ne0$, divide
\eqref{eq:closure-separate} by $h^2$. Nonnegativity is precisely
a lower bound $\rho$ for the squared distance of every such
matrix from $A$. At $h=0$ the inequality holds automatically.
Consequently the largest admissible $\rho\geq0$ is the squared
distance to the type. This proves (i), including at singular $R$.

In (ii) the denominator has order exactly $l$ and the numerator
of $A_s-A$ vanishes through degree $l$. Thus $A_s-A=O(s)$
and the matrices belong to the indicated type. Conversely, apply
\cref{lem:closure-arc} below to $h$ and the real coordinate
vector of $F-hA$. It yields precisely \eqref{eq:closure-coeff}.
\end{proof}

\begin{example}[A mixed type certified by first-order coefficients]
\label{ex:closure-mixed-first}
The large uniform bound in \eqref{eq:closure-polys} can be
unnecessary even when a mixed witness is essential. Consider
\[
 A=(1+\mathrm i)E_{12}\ \oplus\ [1]\ \oplus\ (J_0+\mathrm iD)
\]
with $E_{12}$ in size two and $D=\diag(1,-1)$. The three real
parts have disjoint spectra $\{0\},\{1\},\{\mathrm i,-\mathrm i\}$.
Thus an exact real witness would restrict to the first block,
which has none by \cref{ex:defective-outside-real-witnesses}.
No pure negative type is possible in odd dimension. The isolated
nonreal pair of the real part also excludes approximation with
a pure positive witness, by the spectral-plane argument in
\cref{ex:closure-obstruction}.

Use the type $(2,1,1)$, permuting the witness coordinates to
$(1,-1,1,J_0)$ in block diagonal order. Set $c=1$ and take
\[
 R(s)=\begin{pmatrix}1&1\\s&-s\end{pmatrix}\oplus I_3,\qquad
 C(s)=s\begin{pmatrix}1&-\mathrm i\\ \mathrm i&-1\end{pmatrix}
       \oplus[1]\oplus(J_0+\mathrm iD).
\]
These are linear in $s$ and $C(s)$ belongs to the fixed real
solution space. The first block of $R(s)C(s)R(s)^{-1}$ is
\[
 \begin{pmatrix}0&1+\mathrm i\\s^2(1-\mathrm i)&0\end{pmatrix},
\]
and the other two blocks are unchanged. Hence $h=-2s$ and
$F-hA=O(s^3)$, which verifies \eqref{eq:closure-coeff} with
$l=1$. A fixed permutation of the columns of $R(s)$ and the
corresponding change of basis of $C(s)$ restore the original
type order, changing at most the common sign of $h,F$.
\end{example}

\subsubsection{Why finitely many coefficients suffice}
The following auxiliary result supplies the degree bound in
\cref{thm:closure-real}. The first test of that theorem is already
exact without it. For the general theory of effective curve
selection see \cite{BasuRoySelection}. We give a direct argument
for homogeneous quotients so the order of truncation is explicit.

\begin{lemma}[Finite coefficients for a homogeneous quotient]
\label{lem:closure-arc}
Let $h:\R^k\to\R$ and $G:\R^k\to\R^a$ be homogeneous polynomials
of degree $r\geq1$ with $h\not\equiv0$. Suppose
\[
 \inf_{h(z)\ne0}\frac{\|G(z)\|^2}{h(z)^2}=0 .
\]
There are an integer $0\leq l\leq\lfloor r(2r+1)^k/2\rfloor$
and a real polynomial vector $Z(s)$ of degree at most $l$ such that
$h(Z(s))$ has order $l$ at zero and every entry of $G(Z(s))$
has order at least $l+1$. A zero polynomial has infinite order.
\end{lemma}

\begin{proof}
\emph{Step 1. A polynomial system with finitely many critical points.}
For $t>0$ maximize over $\R^k$ the function
\[
 \Psi_t(z)=t h(z)^2-\sum_{j=1}^a G_j(z)^2
                       -\sum_{i=1}^k z_i^{2r+2}.
\]
The top-degree term makes $\Psi_t$ tend to $-\infty$ at infinity.
The first two terms have positive sum at some $z$ by hypothesis.
Replacing that $z$ by a sufficiently small positive multiple
makes the whole expression positive by homogeneity. Thus a
maximizer exists and satisfies $h(z)\ne0$ and
$\|G(z)\|^2<t h(z)^2$. It solves the critical equations
\begin{equation}
 z_i^{2r+1}=P_i(t,z):=\frac{1}{2r+2}
       \partial_{z_i}\left(t h(z)^2-\sum_{j=1}^a G_j(z)^2\right),
 \qquad 1\leq i\leq k .
 \label{eq:closure-critical}
\end{equation}
We now use complex solutions of these polynomial equations,
retaining the real maximizers on the positive $t$ axis.

Put $\mathcal B=\{\beta:0\leq\beta_i\leq2r\}$ and
$M=|\mathcal B|=(2r+1)^k$. In any monomial, replace a factor
$z_i^{2r+1}$ by $P_i$ whenever possible, using a fixed order
of reduction. Each substitution decreases total $z$-degree by
two and increases $t$-degree by at most one. At every solution,
all polynomial values therefore reduce to combinations of the
$M$ monomials $z^\beta$ with $\beta\in\mathcal B$. For any
finite list of distinct solutions, evaluations of these monomials
span all functions on the list. Indeed one can separate a chosen
point from each other point by a linear polynomial, multiply
the separators, normalize at the chosen point, and then reduce.
Thus there are at most $M$ distinct solutions for each fixed $t$,
and their monomial evaluation vectors are linearly independent.

\emph{Step 2. A degree estimate for scalar equations.}
For a homogeneous polynomial $f$ of degree $d_f$, reduce
$f(z)z^\alpha$ for every $\alpha\in\mathcal B$. Use the resulting
coefficients as the rows of a matrix $T_f(t)$ in the ordered
monomial list. At a solution, $v(z)=(z^\beta)_{\beta\in\mathcal B}$
is a nonzero column vector satisfying $T_f(t)v(z)=f(z)v(z)$.
Thus the monic polynomial
\[
 \chi_f(t,u)=\det(uI_M-T_f(t))
\]
annihilates every value $f(z)$. No uniqueness of polynomial
reduction is needed. An entry at $(\alpha,\beta)$ has $t$-degree
at most $(d_f+|\alpha|-|\beta|)/2$ when nonzero. In a principal
minor of size $j$, the total row and column degrees cancel
in each product. Therefore
\begin{equation}
 \deg_t [u^{M-j}]\chi_f(t,u)\leq\lfloor jd_f/2\rfloor
 \label{eq:closure-minor}
\end{equation}
for every nonzero coefficient. Apply this construction to each
coordinate $z_i$ and to $h$.

\emph{Step 3. Selecting one branch.}
For each coordinate take the square-free part of its monic
equation over $\C(t)$. On a sufficiently small punctured complex
disc about zero its coefficients have no poles and its discriminant
does not vanish. This is possible because the exceptional
nonzero parameters form a finite set. The roots there are locally
holomorphic by the implicit function theorem. They continue
along paths in the punctured disc, since they are simple and
remain bounded by the root bound for the original monic polynomial
with coefficients in $\C[t]$. Continuation around zero permutes
the finitely many roots. On the positive radius choose all
branches by continuation from one point. For a sequence of
positive parameters tending to zero, a subsequence of the real
maximizers must follow one fixed tuple of these coordinate
branches.

Let $q$ be the length of the orbit of that tuple under continuation
once around zero. The substitution $t=s^q$ makes the tuple
single-valued on the punctured $s$-disc, since a loop there goes
$q$ times around the original puncture. Boundedness gives a
removable singularity at zero in each coordinate. Write the
resulting analytic tuple as $z(s)$. It has real Taylor coefficients,
because $z(s)$ and $z(s^*)^*$ agree along the selected
positive sequence and hence identically. The same identity theorem
applied to \eqref{eq:closure-critical} makes it a solution for
all small $s$. The determinations $z(\zeta^i s)$ for
$0\leq i<q$, $\zeta=\exp(2\pi\mathrm i/q)$, are distinct at
nonzero small $s$ by the choice of $q$ and separation of the
coordinate roots. Thus $q\leq M$ by Step~1.

On this branch $h(z(s))$ is not identically zero, since it was
nonzero on the selected sequence. Set $l=\operatorname{ord}_0 h(z(s))$.
The inequality at the maximizers implies $G_j(z(s))/h(z(s))\to0$
along that sequence. Each quotient is meromorphic at zero,
so its numerator either vanishes identically or has order
strictly greater than $l$.

\emph{Step 4. Bounding the order and truncating.}
Factor $\chi_h(t,u)=u^b Q(t,u)$ using the largest possible $b$
in $\C[t,u]$. The polynomial $p(t)=Q(t,0)$ is nonzero and
has degree at most $\lfloor Mr/2\rfloor$ by
\eqref{eq:closure-minor}. For sufficiently small positive
$t=s^q$, each $h(z(\zeta^i s))$ is nonzero and $O(s^l)$.
All $q$ values occur among the roots of $Q(t,u)$, counted with
multiplicity even if some values coincide. Indeed the $q$
independent evaluation vectors of Step~1 span an invariant
subspace of $T_h(t)$ on which the matrix is diagonal with these
entries. No such root is removed by division by $u^b$.
The other roots stay bounded by monicity. Taking the product
of roots therefore gives
\[
 |p(t)|\leq C |s|^{ql}=C t^l
\]
for some constant $C$. It follows that
$l\leq\operatorname{ord}_0 p\leq\deg p\leq\lfloor Mr/2\rfloor$.
Truncate the Taylor series of $z(s)$ through degree $l$.
Polynomial substitution leaves all coefficients through that
degree unchanged, proving the assertion.
\end{proof}

\subsubsection{Why the paired-block description can also miss limits}
\begin{example}[A mixed limit without a paired real flag]
\label{ex:closure-mixed-limit}
\Cref{ex:closure-obstruction} shows that allowing a mixed center
in \eqref{eq:closure-flag} admits too many matrices. The converse
can fail as well. Put
\[
 H=\begin{pmatrix}0&1\\1&0\end{pmatrix},\quad
 D=\diag(1,2),\quad U=E_{11},\quad V=E_{22}
\]
in size two. In the order of two-dimensional blocks
$(q_+,r_1,r_2,q_-)$ consider $A=X+\mathrm iY$ with
\begin{equation}
 X=\begin{pmatrix}
 H&U&V&0\\
 0&H&0&U\\
 0&0&H&V\\
 0&0&0&H
 \end{pmatrix},\qquad
 Y=\diag(D,-D,-D,D).
 \label{eq:closure-eight}
\end{equation}
This matrix belongs to $\overline{\EE}$.
To construct approximants, start in the order $(q_1,r_1,q_2,r_2)$
with two direct summands. For $t>0$ take the real parts
\[
 X_1(t)=\begin{pmatrix}H&\sqrt2 tU\\\sqrt2 tU&H\end{pmatrix},
 \qquad
 X_2(t)=\begin{pmatrix}H&\sqrt2 tV\\-\sqrt2 tV&H\end{pmatrix}
\]
and the same imaginary part $\diag(D,-D)$ on each.
The first witness exchanges the blocks, the second is
$\mathfrak J_2$. Direct multiplication gives the two equations.
Use the orthogonal change $q_\pm=(q_1\pm q_2)/\sqrt2$ and the
order in \eqref{eq:closure-eight}. In the real part, the blocks
$(1,2),(1,3),(2,4),(3,4)$ are respectively $tU,tV,tU,tV$.
The reverse blocks are $O(t)$ and the other off-diagonal blocks
are zero. Conjugating by $T_t=\diag(I_2,tI_2,tI_2,t^2I_2)$,
with $T_t$ on the left, gives precisely the four desired upper
blocks and reverse blocks of order $t^2$. The imaginary part
stays fixed. This proves convergence through $\EE$.

We next determine the common real invariant subspaces of $X,Y$.
The positive and negative spectral spaces of $Y$ split every
such subspace by polynomial projections. Within the two positive
copies and within the two negative copies, the projected real
part is $I_2\otimes H$ and the imaginary part is
$\pm I_2\otimes D$. Since $D$ yields both coordinate projections
and $H$ exchanges them, the subspaces have the form
$L_q\otimes\R^2$ and $L_r\otimes\R^2$ in the two multiplicity
spaces. If $L_q$ has a vector with a nonzero $q_-$ coefficient,
the outgoing blocks $U,V$ force both $r_1,r_2$ directions into
$L_r$, by testing the two standard vectors. Any nonzero $L_r$
in turn forces $q_+$ into $L_q$. It follows that every nonzero
proper common invariant subspace is of the form
\[
 F(L)=q_+\oplus(L\otimes\R^2),\qquad L\subseteq\R^2
       \quad\text{in the }(r_1,r_2)\text{ multiplicity space}.
\]
In particular $q_+$ is the unique minimal nonzero invariant
subspace. An invertible real symmetry would preserve it while
reversing the sign of $Y$, impossible since $Y|_{q_+}=D$.
Thus $A\notin\EE$.

If there were an outer pair in \eqref{eq:closure-flag}, its
first subspace and the kernel of the last quotient would be
$F(L)\subseteq F(L')$. Equality of the two outer sizes gives
$\dim L+\dim L'=2$. For $L=0$ both outer $Y$ spectra are
positive, so they cannot be negatives of one another.
Otherwise $L=L'$ is a line. Take a unit vector $(a,b)$ on this
line and the perpendicular unit vector $(-b,a)$. In the
subspace and the quotient the respective upper couplings of
$X$ are $aU+bV$ and $-bU+aV$. The first has diagonal $Y$ blocks
$D,-D$ and the quotient has $-D,D$. After changing the sign
of the quotient's $Y$, any isomorphism must preserve the two
blocks because their spectra are disjoint. Each diagonal map
must commute with $H,D$, hence is scalar. The two couplings
would have to be proportional, contrary to the independence
of $U,V$ and the two real coefficient vectors. This excludes
all nonempty outer pairs. The case without an outer pair would
require $A\in\EE$, already excluded.
\end{example}

\subsection{Consequences for the hierarchy}
\label{sec:closure-geometry}
\begin{corollary}[Positions of the real-witness closures]
\label{cor:closure-chain}
For $n\geq2$,
\begin{equation}
 \PTO\subsetneq\overline{\PP}\subsetneq\overline{\EE}
                \subseteq\CC .
 \label{eq:closure-chain}
\end{equation}
The last inclusion is equality at two and strict for $n\geq3$.
At size two, for $A\in\CC$ put $X_0=X-\frac12\tr(X)I$ and
$\gamma=\frac12\tr X_0^2$. Then
\begin{equation}
 \overline{\PP}=\{A\in\CC:\ Y=0\ \text{or}\ \gamma\geq0\},
 \qquad \overline{\EE}=\CC .
 \label{eq:closure-two}
\end{equation}
At size one all four sets in \eqref{eq:closure-chain} are the
real scalars.
\end{corollary}
\begin{proof}
The first strictness follows from \eqref{eq:parity-trace-limit}
and $\PTO\subseteq\EE$. For the next one take
$J_0+\mathrm iD$ of \cref{ex:negative-square} and append distinct
real scalars when necessary. Its real part has a simple conjugate
pair $\pm\mathrm i$. In any sufficiently small neighborhood that
pair remains nonreal and isolated. The associated real spectral
plane varies continuously, and the compression of the imaginary
part to it by the spectral projection remains nonzero, as in
\cref{ex:closure-obstruction}. A commuting real involution
restricts to $\pm I$ there, since the real part has no invariant
line in that plane. It cannot reverse the nonzero compression.
This excludes the whole neighborhood from $\PP$, whereas the
given matrix is in $\EE$.

The last inclusion follows from $\EE\subseteq\GG$. For $n\geq3$
take $X=\diag(1,\ldots,n)$ and $Y=E_{12}+E_{13}+E_{23}$.
Then $A=X+\mathrm iY$ is triangular with distinct real spectrum.
In a neighborhood of this pair the real part still has distinct
real eigenvalues with a real eigenbasis depending continuously
on the entries. One may project the original coordinate vectors
by the individual spectral projections. In this basis all three
indicated entries of the imaginary part remain nonzero. Any
real intertwiner must be diagonal and those three entries require
$s_1=-s_2$, $s_1=-s_3$, $s_2=-s_3$. This precludes invertibility.
Thus even $\QQ$ contains points outside $\overline{\EE}$ in these
sizes. Every ordinary word in $X,Y$ with at least one $Y$ has
zero trace in this example, so the ordinary odd trace equalities
alone do not characterize $\overline{\EE}$.

For $n=2$, reality of the characteristic polynomial implies
$\tr Y=0$ and $X_0Y+YX_0=0$ as in \eqref{eq:eight-two-P-test}.
That test gives the necessary condition in \eqref{eq:closure-two}
by continuity and proves membership for $\gamma>0$ or $Y=0$.
For $\gamma<0$, $X_0^2=\gamma I$ makes $X_0$ itself an invertible
real witness. For $\gamma=0$ choose a nonzero real symmetric
traceless $Z$ with $\tr(ZY)=0$. This is one homogeneous linear
condition on a plane, and $\tr Z^2>0$. Since both matrices are
traceless of size two, $ZY+YZ=\tr(ZY)I=0$. Choose the sign of
$Z$ with $\tr(X_0 Z)\geq0$. For $t>0$,
\[
 \tfrac12\tr(X_0+tZ)^2
 =t\tr(X_0 Z)+\tfrac12t^2\tr Z^2>0 .
\]
The new traceless real part still anticommutes with $Y$, so
normalizing $X_0+tZ$ by the positive square root of this scalar
gives a parity for $A+tZ$. This proves both closure assertions.
\end{proof}

\paragraph{A shortcut when the real part has simple spectrum.}
For either $\mathcal A=\EE$ or $\mathcal A=\PP$, if $X$ has
$n$ distinct eigenvalues over $\C$, then
\begin{equation}
 X+\mathrm iY\in\overline{\mathcal A}
       \quad\Longleftrightarrow\quad X+\mathrm iY\in\mathcal A .
 \label{eq:closure-simple-X}
\end{equation}
Indeed, near $X$ choose a continuously varying complex eigenbasis
for the real part by the individual spectral projections, matching
conjugate columns and taking real columns for real eigenvalues.
Every nonzero entry of $Y$ in the limiting eigenbasis persists
nearby. A real witness at a nearby pair is diagonal in that
basis, with nonzero entries $s_i$ conjugate on paired indices
and real on the fixed indices. The required equations are
$s_i=-s_j$ for every nonzero entry $(i,j)$ of the imaginary
part, including the exclusion of any nonzero diagonal entry.
In the parity case also $s_i^2=1$. Take the entries of a witness
at one sufficiently close approximant and use them in the
limiting eigenbasis. The support can only shrink in this passage,
so the equations still hold. The conjugate pairing of columns
and entries makes the resulting witness real. This proves the
nontrivial implication. In particular points gained by either
closure require a repeated eigenvalue of $X$, even though the
spectrum of $A$ itself can be simple.

\begin{proposition}[Dimensions of the sets added by closure]
\label{prop:closure-dimensions}
Put $h_n=\lfloor n^2/4\rfloor$. At every size at which a class
gains points, the maximal real dimensions of those points are
as follows.
\begin{center}\normalfont\small
\begin{tabular}{@{}lccc@{}}
\toprule
$\mathcal A$ & Sizes & $\dim_{\R} L(\mathcal A)$
    & $\dim_{\R}\mathcal A-\dim_{\R} L(\mathcal A)$\\
\midrule
$\GG$ & $n\geq4$ & $2n^2-n-6$ & $6$\\
$\Nzero,\QQ$ & $n\geq2$ & $2n^2-n-1$ & $1$\\
$\QD$ & $n\geq2$ & $n^2+n-2$ & $1$\\
$\PP,\EE$ & $n\geq2$ & $n^2+2h_n-1$ & $1$\\
\bottomrule
\end{tabular}
\end{center}
\end{proposition}
\begin{proof}
We use the standard semialgebraic dimension facts
\cite[Proposition~3.16 and Theorem~3.18]{CosteSAG}.
In particular $\dim\overline{\mathcal A}=\dim\mathcal A$ and
$\dim L(\mathcal A)<\dim\mathcal A$ for a nonempty
semialgebraic set. To see the strict inequality, take a finite
semialgebraic stratification compatible with the set and its
closure and satisfying the frontier condition. Every stratum
added by closure is incident to a stratum of the set and has
strictly smaller dimension. All the classes are semialgebraic by
their finite polynomial tests with auxiliary real variables,
using real and imaginary coordinates and projection.

\emph{Jordan restrictions.}
For a fixed Jordan type write $z$ for the complex dimension of
its centralizer and $b$ for the number of distinct eigenvalues.
In $\CC$ the real dimension is $2(n^2-z)+b$. Each conjugate pair
contributes two real parameters, and each real root contributes
one. By the block count in \cref{thm:rank-antilinear},
$z=\sum_{\lambda,j}b_{\lambda,j}^2\geq n$, where $b_{\lambda,j}$
counts blocks of length at least $j$. In $\CC\setminus\GG$ a
nonreal conjugate pair must have multiplicity at least two
on each side, giving $b\leq n-2$. At least one of the two
partitions has more than one block, whence
$z-n=\sum_{\lambda,j}b_{\lambda,j}(b_{\lambda,j}-1)\geq2$.
The partitions $(2)$ and $(1,1)$ at one nonreal pair with all
remaining roots simple and real attain both bounds.
For $L(\Nzero)$ and $L(\QQ)$, a block $J_2(x)$ with $x\ne0$
real and all other roots real, simple and different from $x$
gives $z=n$, $b=n-1$. This attains the strict dimension bound
in both cases.

\emph{Diagonal weights.}
For $c$ directed components of sizes $n_i$, the largest dimension
in \cref{thm:closure-diag} is
\[
 \sum_i(n_i^2+n_i-1)+2\sum_{i<j}n_i n_j=n^2+n-c .
\]
Indeed \cref{prop:metric-dimensions} gives the first sum, attained
on full internal supports. The second counts the arbitrary complex
upper blocks. The component partitions and orders have finitely
many choices. A matrix added by closure needs $c\geq2$ and a
nonzero cross block, since otherwise the diagonal metrics combine.
Two full components with a nonzero upper block attain the bound.

\emph{Real witnesses.}
Both classes have dimension $n^2+2h_n$ by
\eqref{eq:ER-parameter-count} and \eqref{eq:real-parity-dim}.
To attain one less even in $\overline{\PP}\setminus\EE$, take
a real line $F$ in a real hyperplane $W$ of $\R^n$. In an adapted
real basis use the form
\begin{equation}
 A=\begin{pmatrix}
 \lambda & B & u\\
 0 & C & D\\
 0 & 0 & \lambda^*
 \end{pmatrix},
 \qquad \lambda=x+\mathrm i y,\quad y\ne0,\qquad
 C\in\PP\ \text{of size }m=n-2 .
 \label{eq:closure-dimension-family}
\end{equation}
The flag is $F\subseteq W$ and the center is omitted at $n=2$.
By \cref{thm:closure-flag} these matrices lie in $\overline{\PP}$.
Choose the center from a full-dimensional part of $\PP$ with
$\operatorname{Re}C$ having distinct real eigenvalues disjoint
from $x$. Such a part exists by \eqref{eq:real-parity-dim},
using a balanced signature, a diagonal real part and a connected
bipartite support for the imaginary part. Distinct real roots
and the scalar common commutant persist on an open part of
the parameter space. For $m=0,1$ the assertion is immediate.

Require the double eigenvalue $x$ of $X=\operatorname{Re}A$
to have a single Jordan block. This is a nonempty open rank
condition in the indicated family, attained for $B=D=0$, $u=1$.
Then $F=\ker(X-xI)$ and $W=\operatorname{ran}(X-xI)$, since
the latter space lies in $W$ and has dimension $n-1$.
In particular the flag is recovered from $A$. Every invertible
real matrix commuting with $X$ preserves $F$, on which $Y$
acts as the nonzero real scalar $y$. Anticommutation is
impossible there. This proves the required exclusion from $\EE$.

The line has $n-1$ parameters and the hyperplane through it has
$n-2$. Choose a local adapted basis depending on the flag, so
there is no additional basis count. The scalar contributes two
parameters, the center contributes $m^2+2h_m$ with $h_0=0$,
and the upper blocks contribute $2(2m+1)$. Since the flag is
recoverable, the sum is
\[
 (2n-3)+2+(m^2+2h_m)+2(2m+1)
   = n^2+2h_n-1 ,
\]
using $h_{n-2}=h_n-n+1$. This proves both last entries.
\end{proof}

\paragraph{From classes to exact codes.}
Closures preserve inclusion. They need not preserve a prescribed
combination of membership and exclusion. The example in
\cref{sec:classification-geometry-link} shows why a list of
exact codes alone cannot decide which individual matrices can
be approached from another code.

To count the codes permitted by nesting alone, we first establish
that the inclusion order has no missing relations.

\section{Completeness, minimum separating families and nesting counts}
\label{sec:all-nesting-counts}
\subsection{Completeness of the inclusion order}
\label{sec:hierarchy-completeness}

We now prove \cref{main:order}, including the converse to the
path criterion. We work at fixed size $n$ and allow the witnesses
in different definitions to be chosen independently.
We first construct a certificate without using the intersection
catalogue. We then prove its optimality in \cref{sec:optimal-separation}.

\begin{theorem}[Complete inclusion order of the twenty-one classes]
\label{thm:hierarchy-complete}
For $n\geq2$, every inclusion between two classes in
\cref{def:hierarchy-classes} follows by transitivity from
\cref{fig:hierarchy} and the following additional relations in
the indicated size. Equalities can be used in both directions.
\[
\begin{array}{c@{\quad}l}
 n & \text{Additional relations}\\\hline
 2 & \CC=\GG=\mathcal J=\UA=\US,\quad
      \VT=\VS=M_2(\C),\\
   & \QQ\subseteq\PP,\quad \HH\subseteq\PTO,\quad\HH\subseteq\VO\\[2pt]
 3 & \CC=\GG,\quad \UA=\US,\quad \VT=\VS,\quad
      \mathcal J\subseteq\US\cap\VS\\[2pt]
 4\text{--}7 & \VT=\VS\\
 \geq8 & \text{None}
\end{array}
\]
At $n=1$ the four transpose classes are $\C$ and the other
seventeen classes are $\R$. For $n\geq8$ the twenty-one classes
are distinct and the $28$ arrows of \cref{fig:hierarchy} form
their Hasse diagram.

The sixteen base matrices in \cref{tab:optimal-separators}
certify the order at every size. For each $n$, take the sublist
in \cref{tab:optimal-sublists} and adjoin disjoint real scalar
summands to reach size $n$. The resulting matrices meet every
nonempty difference $X\setminus Y$ between the classes.

Counting unordered pairs of distinct \emph{labels}, even when
the two sets agree, gives
\begin{equation}
\begin{array}{c|rrr|r}
 n & \text{Equal} & \text{Strictly nested} & \text{Incomparable}
 & \text{Total}\\\hline
 1 &142&68&0&210\\
 2 &11&139&60&210\\
 3 &3&94&113&210\\
 4\text{--}7 &1&83&126&210\\
 \geq8 &0&83&127&210
\end{array}
\label{eq:hierarchy-pair-counts}
\end{equation}
\end{theorem}

\Needspace{44\baselineskip}
\paragraph{Reading the order at a given size.}
For a class $X$ let $X_n$ denote its size-$n$ part. The entry in
row $X$ and column $Y$ of \cref{fig:separation-map} records
\[
 d(X,Y)=\min\{n\geq1:X_n\setminus Y_n\ne\varnothing\},
 \qquad \min\varnothing=\infty .
\]
Padding preserves all memberships, as proved in Step~2 below.
Thus $X_n\subseteq Y_n$ exactly when $n<d(X,Y)$. Since the
sublists in the theorem meet every nonempty difference, the
finite entries are the least base sizes $d_i$ with $B_i\in X\setminus Y$.

Read both directions of a pair. In the two outlined cells,
$B_{14}$ gives $d(\JJ,\US)=4$ and $B_{11}$ gives $d(\US,\JJ)=3$.
The small-size relations in the theorem supply the lower bounds.
Consequently $\JJ=\US$ through size two, $\JJ\subsetneq\US$ at
size three, and the classes are incomparable from size four onward.

% Each row carries its label and the 21 thresholds in code order.
% Zero encodes infinity. hierarchy_checks.py checks the data against the
% base witnesses and all five inclusion orders.
\begin{figure}[!htbp]
\centering
\begingroup
\definecolor{sepMain}{HTML}{245884}
\definecolor{sepReal}{HTML}{85520E}
\definecolor{sepAdj}{HTML}{316557}
\definecolor{sepAnti}{HTML}{7C3C61}
\definecolor{sepTrans}{HTML}{864325}
\colorlet{sep1}{eulerR!9}
\colorlet{sep2}{eulerR!23}
\colorlet{sep3}{eulerR!44}
\colorlet{sep4}{inkblue!87}
\colorlet{sep8}{eulerPTO!95!black}
\begin{tikzpicture}[x=6.69mm,y=-5.65mm,
  every node/.style={inner sep=0pt,outer sep=0pt},
  axis/.style={font=\footnotesize},
  entry/.style={font=\small\sffamily}]
% The five groups and their order match the witness table.
\foreach \lo/\hi/\col/\titletext in {
  0/8/sepMain/{Main sequence},
  8/11/sepReal/{Real conj.},
  11/14/sepAdj/{Adjoint},
  14/17/sepAnti/{Antiunitary},
  17/21/sepTrans/{Transpose}}{
  \fill[\col!9] (\lo,-1.17) rectangle (\hi,0);
  \fill[\col!9] (-1.60,\lo) rectangle (0,\hi);
  \draw[\col,line width=1.1pt] (\lo+.04,-1.17) -- (\hi-.04,-1.17);
  \draw[\col,line width=1.1pt] (-1.60,\lo+.04) -- (-1.60,\hi-.04);
  \node[font=\scriptsize\sffamily\bfseries,text=\col]
      at ({(\lo+\hi)/2},-1.80) {\titletext};
}
\node[axis,text=inkblue] at (-.80,-.58) {$X\backslash Y$};
\newcommand{\seprow}[3]{%
  \node[axis] at (-.80,{#1-.5}) {$#2$};
  \ifnum#1=10
    \node[font=\scriptsize] at (9.35,-.58) {$#2$};
  \else\ifnum#1=11
    \node[font=\scriptsize] at (10.42,-.58) {$#2$};
  \else
    \node[axis] at ({#1-.5},-.58) {$#2$};
  \fi\fi
  \foreach \val [count=\idx] in {#3}{%
    \ifnum\val=0
      \ifnum\idx=#1
        \fill[eulerH!13] (\idx-.98,#1-.98) rectangle (\idx-.02,#1-.02);
        \node[entry] at (\idx-.5,#1-.5) {$=$};
      \else
        \node[axis,text=eulerH] at (\idx-.5,#1-.5) {$\subseteq$};
      \fi
    \else
      \fill[sep\val] (\idx-.98,#1-.98) rectangle (\idx-.02,#1-.02);
      \node[entry] at (\idx-.5,#1-.5)
         {\ifnum\val>3\color{white}\bfseries\fi\val};
    \fi
  }}
  \seprow{1}{\CC}{0,4,2,2,2,2,2,2,2,2,2,3,2,2,3,3,2,3,3,2,2}
  \seprow{2}{\GG}{0,0,2,2,2,2,2,2,2,2,2,3,2,2,3,3,2,3,3,2,2}
  \seprow{3}{\RR}{0,0,0,2,2,2,2,2,2,2,2,3,2,2,3,3,2,3,3,2,2}
  \seprow{4}{\Nzero}{0,0,0,0,2,2,2,2,2,2,2,3,2,2,3,3,2,3,3,2,2}
  \seprow{5}{\QQ}{0,0,0,0,0,2,2,2,3,3,2,3,2,2,3,3,2,3,3,2,2}
  \seprow{6}{\QD}{0,0,0,0,0,0,2,2,3,3,2,3,2,2,3,3,2,3,3,2,2}
  \seprow{7}{\HH}{0,0,0,0,0,0,0,2,3,3,3,0,0,0,0,0,3,0,0,3,2}
  \seprow{8}{\RSym}{0,0,0,0,0,0,0,0,0,0,0,0,0,0,0,0,0,0,0,0,0}
  \seprow{9}{\EE}{0,0,2,2,2,2,2,2,0,2,2,3,2,2,3,3,2,3,3,2,2}
  \seprow{10}{\PP}{0,0,2,2,2,2,2,2,0,0,2,3,2,2,3,3,2,3,3,2,2}
  \seprow{11}{\PTO}{0,0,2,2,2,2,2,2,0,0,0,3,2,2,0,0,0,3,3,2,2}
  \seprow{12}{\JJ}{0,0,2,2,2,2,2,2,2,2,2,0,2,2,4,4,2,4,4,2,2}
  \seprow{13}{\JO}{0,0,2,2,2,2,2,2,2,2,2,0,0,2,4,4,2,4,4,2,2}
  \seprow{14}{\JS}{0,0,2,2,2,2,2,2,2,2,2,0,0,0,4,4,2,4,4,2,2}
  \seprow{15}{\UA}{0,0,2,2,2,2,2,2,2,2,2,3,2,2,0,4,2,3,3,2,2}
  \seprow{16}{\US}{0,0,2,2,2,2,2,2,2,2,2,3,2,2,0,0,2,3,3,2,2}
  \seprow{17}{\UO}{0,0,2,2,2,2,2,2,0,2,2,3,2,2,0,4,0,3,3,2,2}
  \seprow{18}{\VT}{1,1,1,1,1,1,1,1,1,1,1,1,1,1,1,1,1,0,8,2,2}
  \seprow{19}{\VS}{1,1,1,1,1,1,1,1,1,1,1,1,1,1,1,1,1,0,0,2,2}
  \seprow{20}{\VO}{1,1,1,1,1,1,1,1,1,1,1,1,1,1,1,1,1,0,8,0,2}
  \seprow{21}{\CSym}{1,1,1,1,1,1,1,1,1,1,1,1,1,1,1,1,1,0,0,0,0}
\foreach \k in {0,8,11,14,17,21}{
  \draw[eulerH!60,line width=.45pt] (-1.6,\k) -- (21,\k);
  \draw[eulerH!60,line width=.45pt] (\k,-1.17) -- (\k,21);
}
% Reflected cells for J and U_S in the accompanying example.
\foreach \rowidx/\colidx in {12/16,16/12}{
  \draw[black,line width=.78pt,rounded corners=.6pt]
    (\colidx-.95,\rowidx-.94) rectangle (\colidx-.05,\rowidx-.06);
  \draw[white,line width=.36pt,rounded corners=.35pt]
    (\colidx-.895,\rowidx-.88) rectangle (\colidx-.105,\rowidx-.12);
}
\node[anchor=west,font=\footnotesize] at (-1.58,22.08)
  {$\subseteq$\enspace Inclusion in every size};
\node[anchor=west,font=\footnotesize] at (6.65,22.08)
  {First size of $X\setminus Y$};
\foreach \k/\val in {0/1,1/2,2/3,3/4,4/8}{
  \fill[sep\val] (15.22+1.20*\k,21.60) rectangle (16.22+1.20*\k,22.56);
  \node[entry] at (15.72+1.20*\k,22.08)
    {\ifnum\val>3\color{white}\bfseries\fi\val};
}
\end{tikzpicture}
\endgroup
\caption[First counterexamples to the inclusions]{%
Read from row $X$ to column $Y$. A number $d$ means that
$X\subseteq Y$ for $n<d$ and $X\setminus Y\ne\varnothing$
for every $n\geq d$. The diagonal records equality.
The five groups follow the code order $(s,e,j,u\mid v)$.
The outlines compare $\JJ$ with $\US$. The two $8$'s in
the $\VS$ column are both witnessed by $B_{16}$ of
\cref{tab:optimal-separators}.}
\label{fig:separation-map}
\end{figure}

\FloatBarrier
\begin{proof}[Proof of \cref{thm:hierarchy-complete}]
\emph{Step 1. Inclusions and small-size equalities.}
Only the universal arrows of \cref{fig:hierarchy} are used at this
stage. The main sequence follows from \cref{thm:pseudo,thm:quasi,prop:metric-refinements}
and the definitions. On the real branch use \eqref{eq:ER-chain},
and on the adjoint branch use
\cref{prop:JO-hierarchy,prop:intertwiner-asymmetry}.
\Cref{prop:UA-position,prop:real-antiunitary} give the antiunitary
arrows. On the transpose branch use \cref{sec:intertwiner-comparison}.
Finally $\RSym\subseteq\CSym\cap\PTO$ follows by taking the identity
for both witnesses. No noninclusion is assumed.

For $n\leq3$, failure of conjugate Jordan matching within $\CC$
would require two distinct nonreal conjugate eigenvalues of
multiplicity at least two each. Thus $\CC=\GG$ by
\cref{thm:pseudo}. The adjoint and antiunitary reductions through
size three follow from \cref{prop:UA-position}. Also
$\VT=\VS$ for $n\leq7$ by \cite[Corollary~2.3]{GarciaTener},
or by the small-block argument in the proof of
\cref{prop:skew-union-thresholds}. At $n=3$ each
$A\in\mathcal J$ also belongs to $\VS$. Indeed,
$A\sim_u A^*$ and $A\sim_u A^\dagger$ imply
$A\sim_u A^*\sim_u A^{\mathsf T}$ by conjugating the second
similarity. Here $\sim_u$ denotes unitary similarity.

At $n=2$ write $A=H+\mathrm iG$ with $H,G$ Hermitian.
Diagonalize $H$ unitarily, then use a diagonal unitary to make
the off-diagonal pair of $G$ real. Both transformed Hermitian matrices are now symmetric,
so $\VS=M_2(\C)$ by \cref{sec:intertwiner-comparison}.
\Cref{lem:two-nesting-inclusions} gives $\QQ\subseteq\PP$ and
$\HH\subseteq\PTO$. On $\HH$ one has $A^*=A^{\mathsf T}$, so
the same orthogonal parity gives $\HH\subseteq\VO$ in this size.
For scalars the two sets in the statement follow directly from the
definitions, with $1$ and $\mathrm i$ distinguishing the two codes.

\emph{Step 2. How to certify the converse.}
Write $\mathfrak C$ for the set of twenty-one class labels. For a
matrix $A$ and a class $X$ put
\[
 M(A)=\{Y\in\mathfrak C:A\in Y\},\qquad
 F_n(X)=\{Y\in\mathfrak C:X\longrightarrow Y\}.
\]
Reachability includes a path of length zero and all relations in
Step~1. In particular, at size two each class points to $\VS$.
For a finite list of size-$n$ matrices indexed by $i\in I$,
call $S_X=\{i\in I:B_i\in X\}$ the signature of $X$.
We have
\begin{equation}
 F_n(X)\ \subseteq\ \{Y\in\mathfrak C:X\subseteq Y\}
 \ \subseteq\ \{Y\in\mathfrak C:S_X\subseteq S_Y\}
 =\bigcap_{i\in S_X}M(B_i).
 \label{eq:hierarchy-sandwich}
\end{equation}
The first inclusion follows from Step~1. For the second,
$X\subseteq Y$ implies $S_X\subseteq S_Y$ for any sample. An empty intersection
means $\mathfrak C$, as happens for $\RSym$ in the lists below.
To prove completeness we will make the two outer sets equal for
every $X$. In particular, every missing implication will have
a counterexample among the same matrices.

A matrix of size $d<n$ on a list is enlarged by adjoining $n-d$
distinct real scalars outside its spectrum. This preserves its
entire code. Indeed, the characteristic polynomial gains a real
monic factor and the Jordan data gain only simple real blocks.
The conditions on $\RR,\Nzero,\QQ$ and conjugate Jordan matching
are unchanged. For $\QD$ one restricts or extends the positive
diagonal metric. The entrywise tests are blockwise. For any
intertwining condition with target $A^*,A^\dagger$ or
$A^{\mathsf T}$ the two off-diagonal equations have disjoint
spectra, so each Sylvester equation has only the zero solution.
An admissible witness therefore restricts to one on the old
block. Conversely, adjoining the identity extends it with every
required symmetry, reality, square and unitarity condition intact.

\emph{Step 3. One collection for all sizes.}
\Cref{tab:optimal-separators} specifies sixteen base matrices.
We use the exact positions of \cref{sec:full-hierarchy-code}.
Write $d_i$ for the base size of $B_i$ and
$\mathcal D_n=\{i:d_i\le n\}$ for the eligible indices. To fix the
extension in Step~2, put
\[
 B_i^{(n)}=B_i\oplus\diag(100,101,\ldots,99+n-d_i)
 \qquad(d_i<n),\qquad B_i^{(d_i)}=B_i .
\]
Every absolute row sum of every base matrix is less than $100$,
so these scalars lie outside its spectrum. We suppress the
superscript when the size is understood. Throughout this proof set
\[
 S=\begin{pmatrix}0&1\\1&0\end{pmatrix},\qquad
 Z=\diag(1,-1),\qquad J_0=\begin{pmatrix}0&1\\-1&0\end{pmatrix}.
\]

\begin{table}[htbp]
\centering\small
\caption{Sixteen matrices separating the hierarchy in every size.
The column $d$ gives $d_i$. In rows 1 and 13 the exterior
location replaces the first four digits.}
\label{tab:optimal-separators}
\renewcommand{\arraystretch}{1.3}
\setlength{\tabcolsep}{4pt}
\begin{tabularx}{\linewidth}{@{}rrcX@{}}
\toprule
$i$ & $d$ & Exact position & $B_i$ at the base size\\\midrule
1 & 1 & $\underline{(M_d(\C)\setminus\CC\mid\bcode3)}$ & $[\mathrm i]$\\
\midrule
2 & 2 & $\wcode{133B|B}$ & $I_2+N_2$ with $N_2=E_{12}$\\
3 & 2 & $\wcode{201S|B}$ & $(1+\mathrm i)N_2$\\
4 & 2 & $\wcode{013B|B}$ & $J_0+\mathrm iZ$ in \cref{ex:negative-square}\\
5 & 2 & $\wcode{533B|B}$ & $\begin{psmallmatrix}1&\mathrm i\\-\mathrm i&2\end{psmallmatrix}$\\
6 & 2 & $\wcode{421S|S}$ & $\begin{psmallmatrix}0&1+\mathrm i\\2-2\mathrm i&1\end{psmallmatrix}$\\
7 & 2 & $\wcode{003S|S}$ & $\begin{psmallmatrix}\mathrm i&1\\0&-\mathrm i\end{psmallmatrix}$ in \cref{prop:intertwiner-asymmetry}\\
8 & 2 & $\wcode{032B|B}$ & $L(1)$ in \eqref{eq:optimal-LG}\\
9 & 2 & $\wcode{331B|S}$ & $G(3)$ in \eqref{eq:optimal-LG}\\
\midrule
10 & 3 & $\wcode{503S|S}$ & Hermitian triangle in \eqref{eq:intersections-H-triangle}\\
11 & 3 & $\wcode{130B|-}$ & $E_{12}+2E_{23}$ in \cref{ex:short-orbit-words}\\
12 & 3 & $\wcode{4200|-}$ & $F$ in \eqref{eq:optimal-F}\\
\midrule
13 & 4 & $\underline{(\CC\setminus\GG\mid\bothdepth)}$ & Mismatched Jordan blocks in \cref{ex:mismatch}\\
14 & 4 & $\wcode{013O|B}$ & $L_4$ in \eqref{eq:UA-minus-without-plus}\\
15 & 4 & $\wcode{2230|-}$ & $N$ in \eqref{eq:optimal-N}\\
\midrule
16 & 8 & $\wcode{032B|O}$ & Real $L_8$ in \cref{prop:skew-union-thresholds}\\
\bottomrule
\end{tabularx}
\end{table}

\emph{Step 4. Verification through size two.}
The scalar $B_1$ belongs to exactly the four transpose classes.
At size two Step~1 gives $\mathcal J=\US=\UA=\GG$ and
$\VS=M_2(\C)$. The two orthogonal tests and the symmetric adjoint
test still have to be checked.
\begin{itemize}
\item For $B_2$ the Jordan defect at one gives
$\RR\setminus\Nzero$. Reality gives $\mathcal P=I$ and the
exchange $S$ is a symmetric orthogonal witness for both adjoint
and transpose. The matrix is nonsymmetric.
\item For $B_3$ the single defective block has size two at zero.
Since both real and imaginary parts equal $N_2$, a real
conjugation witness $R$ would have to satisfy $N_2R=RN_2=0$.
A real adjoint witness would similarly require
$N_2R=RN_2^{\mathsf T}=0$. Neither is invertible.
For transposition take $S$.
\item The matrix $B_4$ is the $t=1$ case of \cref{ex:fullcode-At}.
The matrix $B_5$ is Hermitian and nonsymmetric. Taking
$\mathcal P=Z$ gives both orthogonal parity and the orthogonal
transpose witness.
\item For $A=B_6$ write $A=X+\mathrm iY$. Here
$A^\dagger D=DA$ for $D=\diag(2,1)$ and $A$ is non-Hermitian.
Its characteristic polynomial is $t^2-t-4$. The real conjugation,
adjoint and transpose solutions, in that order, are the real spans of
\[
 C_1=\begin{pmatrix}-1&2\\4&1\end{pmatrix},\qquad
 C_2=\begin{pmatrix}1&0\\0&2\end{pmatrix},\qquad
 C_3=\begin{pmatrix}1&-4\\-4&-2\end{pmatrix}.
\]
Indeed, for a real witness $R$, $XR=RX$ gives $R=aI+bX$, and $YR=-RY$ gives $2a+b=0$.
For the other two equations $XR=RX^{\mathsf T}$ first gives
$R=\left(\begin{smallmatrix}a&b\\b&2a+b\end{smallmatrix}\right)$.
Then $YR=-RY^{\mathsf T}$ gives $b=0$ and
$YR=RY^{\mathsf T}$ gives $b=-4a$. Since $C_1^2=9I$, the matrix
$C_1/3$ is a real parity. None of the $C_i^{\mathsf T}C_i$ is
scalar, excluding $\UO,\JO,\VO$ and hence also $\PTO,\JS$.
\item The matrix $B_7$ has eigenvalues $\pm\mathrm i$. The exchange
$S$ is a symmetric unitary adjoint witness.
\Cref{prop:intertwiner-asymmetry} excludes even an invertible
real conjugation witness and excludes $\VO$.
\end{itemize}

For the last two matrices of size two take
\begin{equation}
 B_8=L(1)=\mathrm i\begin{pmatrix}0&2\\1&0\end{pmatrix},
 \qquad B_9=G(3)=\begin{pmatrix}3\mathrm i&3-4\mathrm i\\
                                    3+4\mathrm i&-3\mathrm i\end{pmatrix}.
 \label{eq:optimal-LG}
\end{equation}
Write $L=L(1)$ and $G=G(3)$. We have $L^2=-2I$ and
\[
 LZ=ZL^*,\qquad LS=SL^{\mathsf T},\qquad LJ_0=J_0L^\dagger .
\]
In particular $L\in\PTO\cap\VO\cap\JO$. For a real symmetric
$O=\begin{psmallmatrix}p&q\\q&r\end{psmallmatrix}$ the equation
$LO=OL^\dagger$ gives $q=0$ and $p=-2r$. No such $O$ is
orthogonal, so \eqref{eq:adjoint-both-signs} excludes $\JS$.
For $G$ we have $G^2=16I$ and $GS=SG^*$, hence
$G\in\QQ\cap\PTO$. Its nonreal diagonal excludes $\QD$.
A real orthogonal witness for adjoint or transpose must commute
with $\operatorname{Re}G=3S$. The two real eigenspaces are lines,
so the only possibilities are $\pm I$ and $\pm S$. Conjugation
by these matrices either fixes $Y=\operatorname{Im}G=3Z-4J_0$
or negates it. Neither result is $Y^{\mathsf T}$ or
$-Y^{\mathsf T}$. This excludes $\JO$ and $\VO$.
Both $L$ and $G$ are nonsymmetric. The equalities
$\mathcal J=\GG=\US$ and $\VS=M_2(\C)$ complete the two codes.

\emph{Step 5. Verification from size three onwards.}
By \cref{ex:hermitian-triangle} the Hermitian matrix $B_{10}$
has no real invertible conjugation witness. Since $A^*=A^{\mathsf T}$
on $\HH$, it also fails $\VO$. The other memberships follow from
$\HH$. The weighted shift $B_{11}$ has a Jordan block of size
three at zero and orthogonal parity $I$. Its reversed word traces
$4$ and $16$ exclude $\VT$ and, by reality, $\mathcal J$
as in \cref{ex:short-orbit-words}.

At size three subtract the diagonal from the triangle $T$ of
\eqref{eq:hierarchy-diagonal-triangle}. This gives
\begin{equation}
 B_{12}=F=\mathrm i\begin{pmatrix}0&2&3\\-1&0&3\\-1&-2&0\end{pmatrix},
 \qquad \mathcal P=\frac15\begin{pmatrix}5&0&0\\0&1&-6\\0&-4&-1\end{pmatrix}.
 \label{eq:optimal-F}
\end{equation}
With $D=\diag(1,2,3)$ we have $F^\dagger D=DF$ and
$F\ne F^\dagger$. Multiplication gives $\mathcal P^2=I$ and
$F\mathcal P=-\mathcal P F=\mathcal P F^*$. To check the exclusions,
put $t(A)=\tr(A^2A^\dagger)$ and $h(A)=\tr([A,A^\dagger]^3)$.
Both are invariant under unitary similarity. Conjugating $A$
conjugates $t(A)$, and replacing $A$ by $A^\dagger$ has the same
effect by cyclicity. Also
$[A^{\mathsf T},A^*]=-[A,A^\dagger]^{\mathsf T}$, so transposition
negates $h(A)$. Here
\[
 t(F)=2\mathrm i,\qquad [F,F^\dagger]=
 \begin{pmatrix}11&7&-1\\7&2&-5\\-1&-5&-13\end{pmatrix},
 \qquad h(F)=432 .
\]
Thus $F$ lies outside $\mathcal J$, $\UA$ and $\VT$.
In particular it misses $\PTO$ and has position $\wcode{4200|-}$.

For $B_{13}=J_2(\mathrm i)\oplus(-\mathrm i I_2)$ the exchange
$S\oplus I_2$ gives both transpose witnesses. The matrix is
nonsymmetric, and the unequal conjugate Jordan partitions exclude
$\GG$ by \cref{ex:mismatch}.

For $B_{14}$, \eqref{eq:UA-minus-without-plus} gives
$L_4\in\UO\setminus\US$. The only real conjugation intertwiners
are multiples of $I_2\otimes J_0$. To see this, commute with
\[
 X=\begin{pmatrix}I_2&I_2\\-I_2&2I_2+J_0\end{pmatrix}
 \quad\text{and anticommute with}\quad Y=\diag(Z,0_2).
\]
The latter condition makes both off-diagonal blocks zero. The former
makes the diagonal blocks equal and forces them to commute with
$J_0$. Anticommutation with $Z$ leaves only the $J_0$ direction,
so no real parity exists. The symmetric involution
$\diag(S,-S)$ implements adjoint similarity. Together with $\UO$
this gives $\VO$ by the orthogonal product rule of
\cref{sec:intertwiner-comparison}, and $\VT=\VS$ in this size.
Finally $L_4$ is nonsymmetric and $\tr((2L_4-3I)^2)=-28$ excludes
real spectrum.

For the last matrix of size four take
\begin{equation}
 B_{15}=N=\begin{pmatrix}
 0&2&\mathrm i&1\\0&0&0&0\\0&1&\mathrm i&1\\0&-\mathrm i&2&-\mathrm i
 \end{pmatrix},\qquad P=I_4+E_{13}-E_{42}.
 \label{eq:optimal-N}
\end{equation}
Since $(P-I_4)^2=0$, direct multiplication with $P^{-1}=2I_4-P$
gives
\[
 P^{-1}NP=J_2(0)\oplus W,\qquad
 W=\begin{pmatrix}\mathrm i&1\\2&-\mathrm i\end{pmatrix},\qquad
 R=\frac1{\sqrt2}\begin{pmatrix}0&1\\2&0\end{pmatrix}.
\]
Here $W^2=I$, so the only defect is at zero and
$N\in\Nzero\setminus\QQ$. Since $R^2=I$ and $WR=RW^*$,
the real involution $P(I_2\oplus R)P^{-1}$ gives $\PP$.
The equality $N(S\oplus S)=(S\oplus S)N^\dagger$ gives $\JS$.
The trace
\[
 \tr\bigl(N^3N^\dagger N(N^\dagger)^2\bigr)=-5\mathrm i
\]
would be real under unitary similarity to $N^*$. This excludes
$\UA$ and hence $\PTO$. Membership in $\VT$ would imply
$N\sim_u N^{\mathsf T}\sim_u N^*$ by transposing the adjoint
similarity. This proves the position $\wcode{2230|-}$.

Finally, the real matrix $B_{16}=L_8$ has orthogonal parity $I$.
By \cref{prop:skew-union-thresholds}, $L_8\in\VO\setminus\VS$.
For a real matrix the adjoint and transpose equations coincide,
so $L_8\in\JO\setminus\JS$. Its four diagonal blocks contribute
$2(9+1+1+9)=40$ to $\tr((2L_8-5I)^2)$ and the six skew block
pairs contribute $-6\cdot16$. The sum $-56$ excludes real spectrum.
\FloatBarrier

\emph{Step 6. Exhaustion of the ordered pairs.}
For each size use the index set $\mathcal I_n\subseteq\mathcal D_n$ in
\cref{tab:optimal-sublists}. We check both ends of
\eqref{eq:hierarchy-sandwich} independently. For reachability,
start with $X$ and repeatedly adjoin the targets of the arrows
and the extra relations in Step~1 until the set stops growing.
For the other end use the codes in \cref{tab:optimal-separators}.

\begin{table}[htbp]
\centering\small
\caption{Sublists certifying the inclusion order. The last column
counts ordered inclusions, including the twenty-one reflexive
pairs. \Cref{thm:optimal-separation} proves optimality.}
\label{tab:optimal-sublists}
\renewcommand{\arraystretch}{1.16}
\begin{tabular*}{.88\linewidth}{@{\extracolsep{\fill}}llrr@{}}
\toprule
$n$ & $\mathcal I_n$ & $|\mathcal I_n|$ & $c$\\\midrule
$1$ & $1$ & 1 & 373\\
$2$ & $1,2,3,4,5,6,7,8,9$ & 9 & 182\\
$3$ & $1,3,4,8,9,10,11,12$ & 8 & 121\\
$4\le n\le7$ & $1,8,9,10,11,12,13,14,15$ & 9 & 106\\
$n\ge8$ & $1,9,10,11,12,13,14,15,16$ & 9 & 104\\
\bottomrule
\end{tabular*}
\end{table}

For a shorter check, fix $I=\mathcal I_n$. The row for $X$ in
\cref{tab:hierarchy-comparison} gives indices
$K\subseteq S_X\subseteq\mathcal I_n$. With
$m_{iY}=\mathbf 1_{\{B_i\in Y\}}$, its two counts are
\[
 |F_n(X)|=m=\sum_{Y\in\mathfrak C}\prod_{i\in K}m_{iY}.
\]
The rightmost sum counts the labels common to the listed matrices.
Its empty product is one. Since
$\bigcap_{i\in S_X}M(B_i)\subseteq\bigcap_{i\in K}M(B_i)$,
equality of the displayed counts forces equality throughout
\eqref{eq:hierarchy-sandwich}. For $n=1$ the single matrix
$B_1=[\mathrm i]$ leaves precisely the four transpose labels
when $X$ is one of them. The other seventeen labels have empty
signatures and each reaches all twenty-one labels.

\begin{table}[!ht]
\centering\small
\caption{Checks for individual classes. Each list $K$ uses
indices in $\mathcal I_n$ from \cref{tab:optimal-sublists}.
The indicated matrices share exactly the $m$ labels reachable
from $X$, including $X$ itself.}
\label{tab:hierarchy-comparison}
\setlength{\tabcolsep}{3pt}
\renewcommand{\arraystretch}{1.12}
\begin{tabular*}{\linewidth}{@{\extracolsep{\fill}}lcrcrcrcr@{}}
\toprule
 & \multicolumn{2}{c}{$n=2$} & \multicolumn{2}{c}{$n=3$}
 & \multicolumn{2}{c}{$4\leq n\leq7$} & \multicolumn{2}{c}{$n\geq8$}\\
\cmidrule(lr){2-3}\cmidrule(lr){4-5}\cmidrule(lr){6-7}\cmidrule(l){8-9}
$X$ & $K$ & $m$ & $K$ & $m$ & $K$ & $m$ & $K$ & $m$\\\midrule
$\CC$ & $3,7$ & 7 & $3,4,12$ & 2 & $11,13$ & 1 & $11,13$ & 1\\
$\GG$ & $3,7$ & 7 & $3,4,12$ & 2 & $10,12,14$ & 2 & $10,12,14$ & 2\\
$\RR$ & $2,3,6$ & 8 & $3,11,12$ & 3 & $10,11,12$ & 3 & $10,11,12$ & 3\\
$\Nzero$ & $3,6$ & 9 & $3,12$ & 4 & $10,12,15$ & 4 & $10,12,15$ & 4\\
$\QQ$ & $6,9$ & 12 & $9,10,12$ & 5 & $9,10,12$ & 5 & $9,10,12$ & 5\\
$\QD$ & $6$ & 13 & $10,12$ & 6 & $10,12$ & 6 & $10,12$ & 6\\
$\HH$ & $5$ & 19 & $10$ & 14 & $10$ & 14 & $10$ & 14\\
$\RSym$ & $\varnothing$ & 21 & $\varnothing$ & 21 & $\varnothing$ & 21 & $\varnothing$ & 21\\\midrule
$\EE$ & $4,6$ & 8 & $4,12$ & 3 & $12,14$ & 3 & $12,14$ & 3\\
$\PP$ & $6,8$ & 9 & $8,12$ & 4 & $8,12$ & 4 & $12,16$ & 4\\
$\PTO$ & $8,9$ & 11 & $8,11$ & 8 & $8,11$ & 8 & $11,16$ & 8\\\midrule
$\mathcal J$ & $3,7$ & 7 & $3,4,9$ & 7 & $9,10,14,15$ & 3 & $9,10,14,15$ & 3\\
$\JO$ & $7,8$ & 8 & $8,10$ & 8 & $8,10,15$ & 4 & $10,15,16$ & 4\\
$\JS$ & $7$ & 9 & $4,10$ & 9 & $10,14,15$ & 5 & $10,14,15$ & 5\\\midrule
$\UA$ & $3,7$ & 7 & $3,4,11$ & 4 & $10,11,14$ & 3 & $10,11,14$ & 3\\
$\US$ & $3,7$ & 7 & $3,4,11$ & 4 & $8,10,11$ & 4 & $10,11,16$ & 4\\
$\UO$ & $4,9$ & 9 & $4,11$ & 6 & $11,14$ & 5 & $11,14$ & 5\\\midrule
$\VT$ & $1,6$ & 2 & $1,9$ & 2 & $1,9$ & 2 & $1,9,16$ & 1\\
$\VS$ & $1,6$ & 2 & $1,9$ & 2 & $1,9$ & 2 & $1,9$ & 2\\
$\VO$ & $1,2$ & 3 & $1,3$ & 3 & $1,8$ & 3 & $1,16$ & 2\\
$\CSym$ & $1$ & 4 & $1$ & 4 & $1$ & 4 & $1$ & 4\\
\midrule
$\sum_X m$ & &182& &121& &106& &104\\
\bottomrule
\end{tabular*}
\end{table}

For example, at $n=3$ the row for $\PP$ uses $B_8,B_{12}$ as
in \cref{sec:how-separate}. The first excludes $\RR$ and the
second excludes $\mathcal J,\UA,\VT$. The four common labels
are exactly $\PP,\EE,\GG,\CC$. For $\VT$ at $n\ge8$, $B_1$
leaves just the four transpose labels. Then $B_9$ removes
$\VO,\CSym$ and $B_{16}$ removes $\VS$. This last exclusion
is impossible through size seven.

Equivalently, we can count all ordered pairs passing the sample
test directly. The factor for index $i$ below vanishes precisely
when $B_i\in X\setminus Y$. Hence
\[
 c=\sum_{X\in\mathfrak C}\#\{Y:S_X\subseteq S_Y\}
   =\sum_{X,Y\in\mathfrak C}\prod_{i\in \mathcal I_n}
      \bigl(1-m_{iX}(1-m_{iY})\bigr).
\]
For instance, for $n\ge8$ we have
$S_{\PP}=\{9,11,12,15,16\}$. Its contribution is four,
just as for the shorter pair $B_{12},B_{16}$. Grouping by
starting label gives the same subtotals for this sum and for
$\sum_X|F_n(X)|$ computed from the arrows.
\[
\begin{array}{l|rrrrr}
 X & n=1 & n=2 & n=3 & 4\le n\le7 & n\ge8\\\hline
 \CC,\GG,\RR,\Nzero,\QQ,\QD,\HH,\RSym &168&96&57&56&56\\
 \EE,\PP,\PTO &63&28&15&15&15\\
 \mathcal J,\JO,\JS &63&24&24&12&12\\
 \UA,\US,\UO &63&23&14&12&12\\
 \VT,\VS,\VO,\CSym &16&11&11&11&9\\\hline
 c &373&182&121&106&104
\end{array}
\]
Distinct labels are counted separately even when the corresponding
sets agree. Thus all missing implications are witnessed in the
specified sublists, whose union uses exactly sixteen base matrices.

\emph{Step 7. Pair counts and covers.}
Let $e_n$ count pairs of distinct labels defining equal classes and $p_n$ count
strictly nested pairs. At size one these are
$\binom{17}{2}+\binom{4}{2}=142$ and $17\cdot4=68$.
For the four remaining size ranges, mutual reachability in Step~1
gives $e_n=11,3,1,0$, respectively. At size two a group of five
and a group of two give $\binom52+\binom22=11$. The sum of the
$m$-column counts the $21$ diagonal pairs once, each equal pair
twice and each strict inclusion once. Hence
\[
 p_n=\sum_X |F_n(X)|-21-2e_n,\qquad
 \#\{\text{incomparable pairs}\}=210-e_n-p_n.
\]
This gives \eqref{eq:hierarchy-pair-counts}. In particular,
$104-21=83$ strict inclusions remain for $n\geq8$.

Finally, a displayed arrow $X\to Y$ would be redundant only if
a different outgoing arrow $X\to Z$ could start a path to $Y$.
The only sources with several outgoing arrows are
\[
\begin{array}{c|l}
 X & \text{Immediate targets in the figure}\\\hline
 \RSym & \HH,\PTO,\CSym\\
 \HH & \QD,\JS,\US,\VS\\
 \PTO & \PP,\US,\UO\\
 \UO & \EE,\UA\\
 \CSym & \VS,\VO
\end{array}
\]
Within each row no target reaches another under the universal arrows.
Thus for $n\geq8$ every displayed arrow is a cover. Conversely any
path of length at least two between distinct labels has an intermediate
class, so there are no further covers. The five rows contribute $14$
arrows, the other $14$ nonmaximal labels contribute one each, and
$\CC,\VT$ have no outgoing arrows.
\end{proof}

\FloatBarrier
\subsection{Minimum separating families for the hierarchy}
\label{sec:optimal-separation}

The preceding proof gives explicit upper bounds. We now allow
arbitrary complex matrices and prove matching lower bounds.
A \emph{separating family} $\mathcal F\subseteq M_n(\C)$
meets $X\setminus Y$ whenever $X\not\subseteq Y$. Incomparable
classes require witnesses in both directions. Write $b(n)$ for the
least cardinality of such a family. By \eqref{eq:hierarchy-sandwich}
the condition is
\begin{equation}
 \bigcap_{A\in\mathcal F\cap X}M(A)=F_n(X)
 \qquad(X\in\mathfrak C),
 \qquad \bigcap_{\varnothing}M(A):=\mathfrak C .
 \label{eq:optimal-family}
\end{equation}
Indeed, $Y$ is missing on the left exactly when a sampled matrix
lies in $X\setminus Y$. By \cref{thm:hierarchy-complete} these are
precisely the labels outside $F_n(X)$ for a separating family.
Write $b_+(n)$ for the minimum if every label must also be
represented, i.e.\ $\mathcal F\cap X\ne\varnothing$ for all $X$.

A \emph{common collection} is a list of base matrices of possibly
different sizes, each counted once. At size
$n$ we may select any of its matrices of size $d\le n$, padding
each with distinct real scalars outside its spectrum as in Step~2
of \cref{thm:hierarchy-complete}. We require separation at every size.

\begin{theorem}[Minimum separating families]
\label{thm:optimal-separation}
For the twenty-one classes we have
\begin{equation}
 \begin{array}{c|rrrrr}
 n & 1 & 2 & 3 & 4\text{--}7 & \geq8\\ \hline
 b(n) &1&9&8&9&9\\
 b_+(n)&2&10&9&10&10
 \end{array}
 \label{eq:optimal-counts}
\end{equation}
The smallest common collection has sixteen base matrices. The
collection of \cref{thm:hierarchy-complete} attains every $b(n)$
by the sublists $\mathcal I_n$ of \cref{tab:optimal-sublists}. Requiring
every label to be represented raises the common minimum to seventeen.
\end{theorem}

\begin{proof}
\emph{Step 1. The cost of representing every class.}
Every matrix in $\RSym$ belongs to all twenty-one classes, so
such a matrix witnesses no failed inclusion. A family representing
every class must meet $\RSym$. Deleting a real symmetric member
preserves separation. Conversely, adjoining $I_n$ to any separating
family represents every label. For a common collection use the
base matrix $[1]$ with the prescribed padding. At size one a real scalar is necessary
for representation, and its extensions remain real symmetric.
Thus $b_+(n)=b(n)+1$ and the common minimum also increases by
one. We now consider separation alone.

\emph{Step 2. Disjoint differences and the small sizes.}
Each nonempty difference requires a matrix, and disjoint differences
require different matrices. All assertions about individual
inclusions or noninclusions in this proof follow from
\cref{thm:hierarchy-complete}. At $n=1$ there are two distinct
sets, $\R$ and $\C$, so one nonreal scalar such as $[\mathrm i]$
is necessary and sufficient. At every $n\ge2$ the main
sequence requires five different matrices in $\RR$, one in each of
\begin{equation}
 \RR\setminus\Nzero,\quad \Nzero\setminus\QQ,\quad
 \QQ\setminus\QD,\quad \QD\setminus\HH,\quad \HH\setminus\RSym .
 \label{eq:optimal-spectral}
\end{equation}
Two more are needed outside $\RR$, one in $\PTO\setminus\RR$
and one in $\CSym\setminus\CC$. They are distinct since
$\PTO\subseteq\GG\subseteq\CC$.

For the next two differences we need the elementary implications
\begin{equation}
 \UO\cap\RR\subseteq\PTO\quad(n=2,3),\qquad
 \JS\cap\RR\subseteq\PP\quad(n=2).
 \label{eq:optimal-small}
\end{equation}
For the first, let $AO=OA^*$ with $O$ real orthogonal. If
$O^2=I$ take $\mathcal P=O$. Otherwise in a real orthonormal basis
$O$ has a rotation plane of angle $\theta\notin\pi\mathbb Z$
and at most one further sign block. Conjugating the equation
gives $A^*O=OA$, whence $AO^2=O^2A$ and
$AO^{-1}=O^{-1}A^*$. The square of the rotation has no eigenvalue
$1$, so $A$ preserves the splitting. The possible one-dimensional block of $A$ is real. On the plane, adding the two intertwining equations gives
$2\cos\theta\,(A-A^*)=0$. If $\cos\theta=0$, the antilinear
map $OK$ on the plane squares to $-I$. Since $A\in\RR$, the
restriction has a real eigenvalue. For any corresponding eigenvector
$v$, the vector $OKv$ is an eigenvector for the same eigenvalue.
They are independent, since $OKv=cv$ would give $-v=|c|^2v$.
The restriction is therefore a real scalar matrix. In either case
$A$ is real in this real basis and we may take $\mathcal P=I$.

For the second implication, \cref{lem:adjoint-real-sign} gives a
real symmetric orthogonal adjoint witness. A scalar witness gives
$A\in\HH\subseteq\PP$ in size two. Otherwise choose a real
orthonormal basis in which the witness is $\diag(1,-1)$. The
adjoint equation gives
\[
 A=aI+\begin{pmatrix}d&p+\mathrm i q\\-p+\mathrm i q&-d\end{pmatrix},
 \qquad a,d,p,q\in\R .
\]
The square of $A-aI$ is $(d^2-p^2-q^2)I$, so $d^2-p^2\ge q^2$.
For $q=0$ take $\mathcal P=I$. Otherwise
$X=\operatorname{Re}A-aI$ satisfies $X^2=(d^2-p^2)I$ and
anticommutes with $\operatorname{Im}A$. Hence
$\mathcal P=X/\sqrt{d^2-p^2}$ is a real involution satisfying
$A\mathcal P=\mathcal P A^*$. This proves \eqref{eq:optimal-small}.

At sizes two and three, $\UO\setminus\PP$ now forces an eighth
matrix. It misses $\RR$ by \eqref{eq:optimal-small}, misses
$\PTO$ by definition and lies in $\EE\subseteq\CC$. At size two
$\JS\setminus\EE$ forces a ninth. It misses $\RR$ by the second
implication, lies in $\GG$ and misses both $\PTO$ and $\UO$,
which lie in $\EE$.
Thus $b(2)\ge9$ and $b(3)\ge8$.

\emph{Step 3. A further obstruction for every $n\ge4$.}
The difference $\CC\setminus\GG$ now adds an eighth matrix to
the first seven. Suppose eight suffice. Exactly one matrix lies
in each of these eight disjoint differences. The only member in
$\GG\setminus\RR$ therefore belongs to $\PTO$. It must also
witness $\JS\setminus\RR$, so it lies in $\JS\cap\UA$.

Consider four further nonempty differences
\begin{equation}
 \PTO\setminus\mathcal J,\qquad \mathcal J\setminus\JO,\qquad
 \JO\setminus\JS,\qquad \JS\setminus\UA .
 \label{eq:optimal-adjoint}
\end{equation}
They are pairwise disjoint by the adjoint chain. All four lie in
$\GG$ and miss $\JS\cap\UA$. This excludes the two matrices
outside $\GG$, the unique member in $\GG\setminus\RR$ and the
Hermitian matrix. All four non-Hermitian matrices in
\eqref{eq:optimal-spectral} must therefore be used.

Yet $\QD\setminus\mathcal J$ and $\QD\setminus\UA$ are both
nonempty. Only the member in $\QD\setminus\HH$ can witness either,
since $\HH\subseteq\mathcal J\cap\UA$. It must miss both
$\mathcal J$ and $\UA$, which excludes all four differences in
\eqref{eq:optimal-adjoint}, the first because $\PTO\subseteq\UA$.
This contradiction gives $b(n)\ge9$.

\emph{Step 4. A lower bound for a common collection.}
At least nine base matrices must be available by size two. Each
of the following differences first becomes nonempty at the size
on the left.
\[
\begin{array}{c|lll}
3&\HH\setminus\EE&\QD\setminus\UA&\PTO\setminus\mathcal J\\
4&\CC\setminus\GG&\JS\setminus\UA&\UO\setminus\US\\
8&\VO\setminus\VS&&
\end{array}
\]
Indeed, at size two $\HH\subseteq\PTO\subseteq\EE$ and
$\GG=\UA=\mathcal J$. Through size three $\CC=\GG$,
$\mathcal J\subseteq\UA$ and $\UA=\US$. Through size seven
$\VT=\VS$. Within the first row use
$\HH,\PTO\subseteq\UA$ and $\PTO\subseteq\EE$ to see
disjointness. Within the second use $\JS,\UO\subseteq\GG$
and $\UO\subseteq\UA$. A matrix padded from any smaller size
retains its memberships and cannot witness a newly failed
inclusion. Thus at least $9+3+3+1=16$ base matrices are needed.

\emph{Step 5. Attainment.}
By \cref{thm:hierarchy-complete}, the sublists $\mathcal I_n$ meet
every required difference. Their cardinalities in
\cref{tab:optimal-sublists} attain the lower bounds in
Steps~2 and~3, and their union attains the bound in Step~4.
In particular, at size three $B_{10}$ serves both
$\HH\setminus\RSym$ and $\JS\setminus\EE$, a combination
excluded at size two by \eqref{eq:optimal-small}. At size eight
$B_{16}$ replaces $B_8$. The two have identical first four
coordinates, but $B_{16}$ also witnesses $\VO\setminus\VS$.
\end{proof}

\begin{corollary}[Uniqueness within the sixteen-matrix collection]
\label{cor:optimal-unique}
Fix $n$ and let $\mathcal D_n=\{i:d_i\le n\}$ as in Step~3 of
\cref{thm:hierarchy-complete}. For every $I\subseteq \mathcal D_n$,
\begin{equation}
 \{B_i^{(n)}:i\in I\}\ \text{separates the hierarchy}
 \quad\Longleftrightarrow\quad \mathcal I_n\subseteq I .
 \label{eq:optimal-unique}
\end{equation}
Thus $\mathcal I_n$ is the unique inclusion-minimal separating sublist
and the unique sublist of cardinality $b(n)$ that separates.
This uniqueness is relative to the collection in
\cref{tab:optimal-separators} and holds for any of the
prescribed scalar extensions.
\end{corollary}

\begin{proof}
Every superset of $\mathcal I_n$ retains its witnesses. For the converse,
define
\[
 W(X,Y)=\{j\in\{1,\ldots,16\}:B_j\in X\setminus Y\},
\]
testing each base matrix at its own size. By preservation under
scalar extension, the full set of indices witnessing this difference
at size $n$ is $W(X,Y)\cap \mathcal D_n$. If this set is $\{i\}$, then
\emph{every} separating sublist of $\mathcal D_n$ must contain $i$.

\begin{table}[htbp]
\centering\small
\caption{A difference forcing each selected index. For the indicated
sizes, $B_i$ is the sole witness to $X\setminus Y$ among the
eligible matrices of \cref{tab:optimal-separators}.}
\label{tab:optimal-private}
\renewcommand{\arraystretch}{1.12}
\begin{tabular*}{.80\linewidth}{@{\extracolsep{\fill}}rrcc@{}}
\toprule
$i$ & $d_i$ & $X\setminus Y$ & Sizes with sole witness $i$\\\midrule
1 & 1 & $\VT\setminus\CC$ & all\\
2 & 2 & $\RR\setminus\Nzero$ & 2\\
3 & 2 & $\Nzero\setminus\QQ$ & 2--3\\
4 & 2 & $\UO\setminus\PP$ & 2--3\\
5 & 2 & $\HH\setminus\RSym$ & 2\\
6 & 2 & $\QD\setminus\HH$ & 2\\
7 & 2 & $\JS\setminus\EE$ & 2\\
8 & 2 & $\PTO\setminus\RR$ & 2--7\\
9 & 2 & $\QQ\setminus\QD$ & $\geq2$\\
10 & 3 & $\HH\setminus\EE$ & $\geq3$\\
11 & 3 & $\PTO\setminus\mathcal J$ & $\geq3$\\
12 & 3 & $\QD\setminus\UA$ & $\geq3$\\
13 & 4 & $\CC\setminus\GG$ & $\geq4$\\
14 & 4 & $\UO\setminus\US$ & $\geq4$\\
15 & 4 & $\JS\setminus\UA$ & $\geq4$\\
16 & 8 & $\VO\setminus\VS$ & $\geq8$\\
\bottomrule
\end{tabular*}
\end{table}

For each row $i$ of \cref{tab:optimal-private}, let $W_i$
denote $W(X,Y)$ for its displayed difference. To compute $W_i$,
keep the indices of matrices in $X$ from \cref{tab:optimal-separators}
and remove those in $Y$. For instance, the rows in
$\PTO$ have indices $2,5,8,9,11,16$. Removing those in $\RR$
leaves $W_8=\{8,16\}$. Since $d_8=2$ and $d_{16}=8$, index
$8$ alone witnesses this difference for $2\le n\le7$.
The complete calculation gives
\[
\begin{array}{c|ccccccc}
 i &2&3&4&5&6&7&8\\ \hline
 W_i\setminus\{i\} &\{11\}&\{15\}&\{14\}&\{10\}&\{12\}&\{10\}&\{16\}
\end{array}
\]
and $W_i=\{i\}$ for $i=1$ and $9\le i\le16$. In the seven
two-element cases, $W_i\cap \mathcal D_n=\{i\}$ from $d_i$ until the
second base matrix becomes eligible. The singleton cases force
their index at every size starting at $d_i$. This proves the
ranges in the table.

Reading down the last column at any fixed $n$ gives exactly
$\mathcal I_n$. For instance, at $n=3$ the forced indices are
$1,3,4,8,9,10,11,12$. Thus even if every eligible matrix outside
$\mathcal I_n$ is available, none can replace an omitted member of $\mathcal I_n$.
This proves \eqref{eq:optimal-unique}. The cardinality assertion
follows from \cref{thm:optimal-separation}.
\end{proof}
\FloatBarrier

\paragraph{From the whole hierarchy to one class.}
For $n\geq4$ the $\mathcal J$ row of \cref{tab:hierarchy-comparison}
uses four matrices from the optimal sublist $\mathcal I_n$.
Every other row uses at most three. Allowing all eligible indices
in $\mathcal D_n$ gives a shorter list for $\mathcal J$ as well,
since \cref{tab:optimal-separators} gives
\[
 M(B_3^{(n)})\cap M(B_7^{(n)})\cap M(B_{15}^{(n)})
 =\{\mathcal J,\GG,\CC\}=F_n(\mathcal J).
\]
Thus at most three eligible matrices suffice for each starting
class with a failed inclusion. Are four and three necessary under
the respective restrictions? How much can we save by choosing
matrices freely? \Cref{prop:J-separation-choices} answers both
questions for $\mathcal J$ and leads to the general problem in
\cref{sec:shortest-separators}.

\subsection{Counting candidate codes from the hierarchy}
\label{sec:full-nesting-count}
The inclusion order settles what membership in a \emph{single} class
forces. A code specifies several memberships at once. For example,
at $n\geq2$ the classes $\QD$ and $\CSym$ are incomparable, yet
together they force $\RSym$ by \eqref{eq:diagonal-metric-orbits}.
The next count deliberately postpones such joint restrictions
except for the identity defining the main-sequence endpoint.

We count exact positions in \cref{sec:full-hierarchy-code}.
An inclusion $X\subseteq Y$ excludes every assignment with
$A\in X$ and $A\notin Y$. We impose all such inclusions from
\cref{thm:hierarchy-complete}, together with the defining
identity $\RSym=\HH\cap\CSym$ used to encode real symmetry.
The count $N_{\rm nest}^{(21)}(n)$ is an upper bound on the
number of realizable codes. We first count with the universal
arrows and then impose the additional small-size inclusions.

\paragraph{Chain and diamond alphabets.}
For counting, abbreviate the three framed values by
\[
 S=\sqdepth,\qquad O=\cirdepth,\qquad B=\bothdepth .
\]
Here $S,O,B$ stand for exact symbols, with $B$ denoting both
frames. Inside $\GG$ the choices before cross-branch restrictions are
\begin{equation}
 \begin{gathered}
  s\in\{0,1,2,3,4,5,6\},\qquad e,j\in\{0,1,2,3\},\\
  u\in\{0,1,S,O,B\},\qquad
  v\in\{\varnothing,1,S,O,B,3\}.
 \end{gathered}
 \label{eq:full-code-alphabets}
\end{equation}
The unframed $\bcode2$ of \cref{sec:full-hierarchy-code}
groups existing outcomes. It selects $\{S,O,B\}$ in $u$ and
$\{S,O,B,3\}$ in $v$. Underlining it selects $\{S,O,B\}$ in
either coordinate. These unions add no new exact values to
\eqref{eq:full-code-alphabets}.

There are five locations on the transpose branch and one outcome
outside it. The latter is needed even inside $\GG$. For example,
$E_{12}+2E_{23}$ in size three has $v=\varnothing$ by
\cref{ex:short-orbit-words}. The Cartesian product of the five
alphabets inside $\GG$ has
\[
 7\cdot4\cdot4\cdot5\cdot6=3360
\]
formal words. The endpoint identity \eqref{eq:code21-real-symmetric}
excludes the pair $(s,v)=(5,3)$ and the five pairs with $s=6$ and
$v\ne3$. Before any further restrictions each excluded pair has
$4\cdot4\cdot5=80$ choices of $(e,j,u)$. This leaves
\[
 3360-6\cdot80=2880 .
\]
Equivalently, group both Hermitian depths under
$\min(s,5)$. The fifth coordinate recovers which one applies,
so the count is also $6\cdot4\cdot4\cdot5\cdot6$.
No additional symmetry sign is needed.

\paragraph{Universal restrictions.}
The three chain coordinates encode their internal nesting.
The remaining rules for a full code inside $\GG$ are
\begin{equation}
 \begin{aligned}
 e=3 &\ \Longrightarrow\ u=B,\\
 u\in\{O,B\} &\ \Longrightarrow\ e\geq1,\\
 s=5 &\ \Longrightarrow\ j=3,\quad u\in\{S,B\},\quad v\in\{S,B\},\\
 s=6 &\ \Longrightarrow\ (e,j,u,v)=(3,3,B,3).
 \end{aligned}
 \label{eq:full-nesting-rules}
\end{equation}
Indeed, an orthogonal parity gives both antiunitary witnesses.
A real orthogonal conjugation witness also certifies $\EE$.
Every Hermitian matrix lies in $\JS,\US,\VS$. At exact depth
five the transpose test excludes $v=3$. At depth six the matrix
is real symmetric, so the identity witnesses orthogonal parity and
both arms of each diamond. These rules combine the arrows in
\cref{fig:hierarchy} with \eqref{eq:code21-real-symmetric}.
Additional intersection constraints can still exclude assignments.

\paragraph{Counting the real conjugation and antiunitary coordinates.}
For each $e$ the first two rules give the following choices.
The last column adds the requirement $A\in\US$ when needed.
\begin{center}\small
\begin{tabular}{@{}clcc@{}}
\toprule
$e$ & Allowed $u$ & Number & Number with $u\in\{S,B\}$\\
\midrule
$0$ & $0,1,S$ & 3 & 1\\
$1$ & $0,1,S,O,B$ & 5 & 2\\
$2$ & $0,1,S,O,B$ & 5 & 2\\
$3$ & $B$ & 1 & 1\\
\midrule
 & Total & 14 & 6\\
\bottomrule
\end{tabular}
\end{center}
For each $s<5$ this gives $14$ pairs $(e,u)$, four choices
for $j$ and six for $v$. All five such spectral depths therefore
contribute $5\cdot14\cdot4\cdot6=1680$.

At $s=5$ we have $j=3$. Each of $v=S,B$ allows the six pairs
in the last column, giving $12$ choices. At $s=6$ the sole choice
is $\wcode{633B|3}$. The two Hermitian depths therefore contribute
$12+1=13$ choices. The full count inside $\GG$ is
\begin{equation}
 N_{\rm in}=5\cdot14\cdot4\cdot6+12+1=1693 .
 \label{eq:full-nesting-inside}
\end{equation}
Outside $\GG$ the two ambient sets in \cref{sec:full-hierarchy-code}
each allow all six transpose outcomes under the same rules. The
resulting universal bound in $M_n(\C)$ is
\begin{equation}
 \boxed{N_{\rm in}+N_{\rm out}=1693+2\cdot6=1705.}
 \label{eq:full-nesting-total}
\end{equation}

\paragraph{Two checks on the count.}
First, temporarily merge $s=6$ into $s=5$ and $v=3$ into $v=B$.
This forgets the distinction between real symmetry and the other
Hermitian positions with both transpose witnesses. There are then
$6\cdot4\cdot4\cdot5\cdot5=2400$ formal words inside $\GG$.
The corresponding nesting count is
\[
 5\cdot14\cdot4\cdot5+2\cdot6=1412.
\]
Restoring $v=3$ adds $5\cdot14\cdot4$ possibilities below
Hermitian depth and one at $s=6$. Thus $1412+281=1693$.

Second, retaining only the arrows in \cref{fig:hierarchy} would
allow $s=5,v=3$ with any of the six Hermitian pairs $(e,u)$.
The arrows already require $v=3$ at $s=6$. Thus the count with
arrows alone in the full space is
\[
 1680+3\cdot6+1+12=1711 .
\]
The reverse implication $\HH\cap\CSym\subseteq\RSym$ removes
the six spurious choices at $s=5$. This is the only intersection
identity used in the universal count.

\subsection{Dimension-dependent upper bounds on candidate codes}
\label{sec:full-code-small}
\begin{proposition}[Nesting bounds for all twenty-one classes]
\label{prop:full-nesting-count}
The full-code counts under the specified rules are
\begin{equation}
 N_{\rm nest}^{(21)}(n)=
 \begin{cases}
  2 & n=1,\\
  221 & n=2,\\
  467 & n=3,\\
  1141 & 4\leq n\leq7,\\
  1705 & n\geq8 .
 \end{cases}
 \label{eq:full-nesting-small}
\end{equation}
\end{proposition}
\begin{proof}
\emph{The transpose outcomes.}
By \cref{thm:hierarchy-complete}, $\VT=\VS$ through size seven.
This removes $v\in\{1,O\}$, leaving $\varnothing,S,B,3$. At
$n=2$ the equality $\VS=M_2(\C)$ removes $\varnothing$ as well.
At $n=1$ every scalar has $v=3$.

\emph{The two ambient sets.}
The classes $\CC$ and $\GG$ coincide through size three and
differ from size four by \cref{thm:hierarchy-complete}. The exterior
of $\CC$ always contains $\mathrm i I_n$. Thus the number of ambient sets outside
$\GG$ is one for $n\leq3$ and two thereafter. Multiplication by the
number of allowed transpose outcomes gives respectively
$1,3,4,8,12$ outside candidates in the five size ranges.

\emph{Sizes $n\geq8$ and $4\leq n\leq7$.}
For $n\geq8$ we impose \eqref{eq:full-nesting-rules} alone and use
\eqref{eq:full-nesting-total}. At sizes four through seven, the
transpose reduction replaces six outcomes by four for $s<5$.
Both Hermitian depths already require $\VS$, so they retain
$12+1$ possibilities. Hence
\[
 N_{\rm in}=5\cdot14\cdot4\cdot4+13=1133,\qquad
 N_{\rm in}+N_{\rm out}=1133+8=1141 .
\]

\emph{Size three.}
The three-dimensional row of \cref{thm:hierarchy-complete} gives
$\mathcal J\subseteq\UA=\US$ and $\mathcal J\subseteq\VT=\VS$.
Consequently the only $u$ values are $0,S,B$, and $j>0$ requires
both $u\in\{S,B\}$ and $v\in\{S,B,3\}$.

For each $s<5$ separate $j=0$ from the three positive depths.
At $j=0$ the four values of $e$ allow $2,3,3,1$ choices of $u$,
respectively, and $v$ has four choices. At each positive $j$
the corresponding numbers are $1,2,2,1$, and $v$ has three choices.
Thus each such $s$ contributes
\[
 (2+3+3+1)\cdot4+3(1+2+2+1)\cdot3=36+54=90 .
\]
The two Hermitian depths still contribute $12+1=13$. Therefore
\[
 N_{\rm in}=5\cdot90+13=463,\qquad
 N_{\rm in}+N_{\rm out}=463+4=467 .
\]

\emph{Size two.}
Here $\GG=\mathcal J=\UA=\US$ by \cref{thm:hierarchy-complete}.
Inside $\GG$ this gives $j\in\{1,2,3\}$ and $u\in\{S,B\}$.
Also $\QQ\subseteq\PP$ and $\HH\subseteq\PTO\cap\VO$. Thus
$s\geq3$ forces $e\geq2$, and $s\geq5$ forces $e=3$ and
$v\in\{B,3\}$.

For each of $s=0,1,2$ there are six pairs $(e,u)$, three choices
of $j$ and three of $v$, giving $54$. For $s=3,4$ the two allowed
values $e=2,3$ give $2+1=3$ pairs, hence $27$ choices per row.
For $s\geq5$ only $(e,j,u)=(3,3,B)$ remains. There is one
choice at each depth, $\wcode{533B|B}$ at $s=5$ and
$\wcode{633B|3}$ at $s=6$. Therefore
\[
 N_{\rm in}=3\cdot54+2\cdot27+2=218,\qquad
 N_{\rm in}+N_{\rm out}=218+3=221 .
\]

\emph{Size one.}
Every real scalar has code $\wcode{633B|3}$.
A nonreal scalar is outside $\CC$ and still has $v=3$.
These are the two possible patterns.
\end{proof}

\begin{table}[htbp]
\centering\small
\caption{Nesting bounds for the full code. The first two numerical
columns partition the codes inside $\GG$. The last column includes
the admissible ambient sets outside $\GG$.}
\label{tab:full-nesting-counts}
\begin{tabular}{@{}lrrrrr@{}}
\toprule
Size & $v\ne3$ in $\GG$ & $v=3$ in $\GG$ & All in $\GG$ & Outside $\GG$ & Total\\
\midrule
$1$ & 0 & 1 & 1 & 1 & 2\\
$2$ & 145 & 73 & 218 & 3 & 221\\
$3$ & 327 & 136 & 463 & 4 & 467\\
$4$--$7$ & 852 & 281 & 1133 & 8 & 1141\\
$\geq8$ & 1412 & 281 & 1693 & 12 & 1705\\
\bottomrule
\end{tabular}
\end{table}
The $v=3$ column in \cref{tab:full-nesting-counts} can also be
read off from the proof. The only Hermitian choice with $v=3$
is $s=6$ at every size. For $s<5$ the contributions sum to
$3\cdot18+2\cdot9$ at size two, $5(9+3\cdot6)$ at size three,
and $5\cdot14\cdot4$ from size four. Adding the Hermitian choice
gives $73,136,281$, respectively.

These bounds retain some impossible combinations. For $n\geq8$
the $v=3$ column still includes $14\cdot4=56$ assignments with
$s=4$, one for each allowed $(e,u)$ and $j$. All fail because
$\QD\cap\CSym=\RSym$ forces $s=6$. As a second example,
$(s,e,j,u\mid v)=(5,2,3,S\mid S)$ satisfies the universal rules
but contradicts $\HH\cap\PP=\HH\cap\PTO$ in
\eqref{eq:symmetric-PT-orthogonal}. The count therefore cannot
establish a threshold for realizing all full codes.
\FloatBarrier

\Needspace{23\baselineskip}
\paragraph{From inclusions to intersections.}
The dimension formulas measure each class at fixed size, and the
membership tests locate a given matrix. For real symmetric $X$ with
simple spectrum and arbitrary real $Y$, the parity test for
$X+\mathrm iY$ has sharp cutoff $2n$ or $2n+1$ for $n\geq3$.
The extra letter is needed exactly when $n-1$ has an odd divisor
greater than one. \Cref{thm:odd-exact} proves this in
\cref{chap:trace-lengths}. \Cref{thm:closure-list,prop:closure-dimensions}
determine the twenty-one closures and the dimensions of the
sets added by closure.

\Cref{thm:hierarchy-complete} settles all $210$ pairwise inclusion
questions. By \cref{thm:optimal-separation}, witnessing all failed
inclusions takes one matrix at size one, nine at size two, eight
at size three and nine at every larger size. Requiring a
representative of each class raises the minimum from $b(n)$ to
$b_+(n)=b(n)+1$. Under extension by distinct real scalars outside
the original spectrum, the corresponding minima for a collection
serving all sizes are sixteen and seventeen. Within the sixteen
matrices of \cref{tab:optimal-separators}, \cref{cor:optimal-unique}
identifies the unique shortest sublist at each size.

Counting the codes compatible with these inclusions and the
real-symmetry identity gives the bounds in \cref{tab:full-nesting-counts}.

\Cref{chap:intersections} determines which codes occur.
The diamond and junction comparisons in
\cref{sec:diamond-intersections,sec:hierarchy-junctions} lead to
the ten pairs of coordinates in \cref{sec:general-intersections}.
\Cref{sec:refined-full-count} combines their minimum sizes with
additional conditions on simultaneous membership. For instance,
at $n\geq10$ the nesting bound of $1705$ falls to $593$ by
\cref{prop:refined-full-bounds} and then to $587$ by
\cref{cor:three-better-bounds}. All $587$ codes first occur
together at size sixteen, while the $586$ distinct positive
intersections already stabilize at eight by
\cref{thm:stable-587,thm:positive-586}.

% Intersections, witnesses and realization of all twenty-one memberships.
\chapter{Intersections and exact membership patterns}\label{chap:intersections}

\Cref{main:order} determines what follows from membership in one
class. For example, neither $\QD$ nor $\CSym$ contains the other
when $n\geq2$. Yet imposing both conditions forces real symmetry,
since $\QD\cap\CSym=\RSym$ by \eqref{eq:diagonal-metric-orbits}.
Which tests can a single matrix pass while failing every remaining
test? What is the smallest size of such a matrix?

We now prove \cref{main:patterns}. There are exactly $587$ realizable
patterns as the size varies.
Each persists in every size above its first occurrence, and all
coexist for the first time at sixteen. If instead we prescribe
only the tests to be passed and leave the others free, the
$2^{21}-1$ nonempty selections give $586$ distinct intersections
from size eight onward. The following three thresholds illustrate
why these questions need different arguments.
\begin{itemize}
\item \emph{Eight.} The positive intersections have stabilized,
although only $453$ exact patterns occur
(\cref{thm:full-eight-453,thm:positive-586}).
\item \emph{Ten.} All ten pairs of coordinates have stabilized.
In particular, a matrix can now satisfy both unitary parent tests
while failing both symmetric arms
(\cref{tab:gi-coverage,thm:gi-uv-full}).
\item \emph{Sixteen.} All ten pairs specified by $\wcode{411B|1}$
are individually possible at eight. Realizing the entire code
requires sixteen dimensions (\cref{thm:final-minima}).
\end{itemize}

\paragraph{Using the results.}
For a question about two coordinates, start with the tables indexed
in \cref{tab:gi-coverage}. Inside $\GG$ we use $(s,e,j,u\mid v)$.
Outside $\GG$, \cref{tab:gi-ambient} gives the minimum size for
each choice of ambient region and transpose coordinate.
For any combination of requirements and exclusions, apply
\cref{cor:catalogue-projection-rule} to the catalogue. The
\hyperref[sec:minimum-witness-guide]{witness guide} explains how to recover
a matrix at the minimum size. \Cref{sec:chapter-three-open-ledger}
collects the counts for every size. \Cref{sec:shortest-separators}
returns to the question in \cref{sec:how-separate}. How many
matrices in one class rule out every additional inclusion from it?
For $\mathcal J$ we compare three choices of witnesses. We then
determine the unrestricted minimum for each class and the cost
of including a single $\PP$ separator in a shared family.

\paragraph{Proof dependencies.}
The sixteen matrices in \cref{tab:optimal-separators} already
certify every failed inclusion in \cref{main:order}. To distinguish
finer regions we also use the
\hyperref[sec:auxiliary-examples]{six auxiliary examples} and
construct witnesses at the first size of each region.
We apply the criteria of \cref{chap:classification} first to
the two diamonds in \cref{sec:diamond-intersections}.
On either diamond, membership in both arms may require different
witnesses. We then ask whether the immediate subclasses cover a
given class and whether its immediate superclasses determine it.
The six unions and five intersections in \cref{sec:hierarchy-junctions}
include three questions already settled by the diamonds.

\Cref{sec:general-intersections} compares the main sequence and
the four branches in all ten pairs. Each comparison gives the
first size of every attainable pair of exact values, distinguishing
the two arms of each diamond, their overlap and the bottom class.
\Cref{sec:pair-coverage-index} accounts for all $210$ unordered
pairs of classes. \Cref{tab:gi-low-dimensions} summarizes the
reductions in sizes two and three.

At $\GG$ and $\HH$ we state the two sixteen-pattern classifications
beside their diagrams. Their proofs in \cref{sec:joint-junction-proofs}
use the pairwise results. The first proof combines the pairwise
witnesses with four singleton constructions. The second uses
\cref{prop:real-spectrum-unitary-square-gap,lem:quaternionic-positive-commutant}.
All sixteen patterns occur from size four at $\GG$ and from size
eight at $\HH$. \Cref{sec:junction-selections} counts distinct
unions and intersections at each junction. \Cref{sec:higher-overlaps}
gives tests for higher intersections.

\Cref{sec:refined-full-count} starts from the nesting bounds in
\cref{sec:full-nesting-count}. The ten pair tables and simultaneous
identities give the bounds in \cref{prop:refined-full-bounds}.
Among the key restrictions are the real-spectrum collapse through
five in \cref{cor:ER-real-collapse}, the quaternionic restriction
in \cref{prop:quaternion-adjoint-through-five} and the Hermitian
threshold in \cref{thm:ER-H-seven-collapse,ex:ER-H-eight}.
A positive diagonal metric gives the additional restriction in
\cref{cor:three-better-bounds}.
\Cref{thm:full-two-43,thm:full-three-110,thm:full-four-182,cor:full-five-187,thm:full-six-242,thm:full-eight-453}
determine the catalogue through size nine.
\Cref{thm:late-thirteen} settles the thirteen delayed positions
in the size-eight candidate list. \Cref{thm:stable-587,thm:final-minima,cor:full-all-sizes}
complete the determination of all minimum sizes.
\Cref{sec:five-class-reductions} illustrates the resulting rule
on five classes, with a separate proof by distinguishing witnesses.

In each case the exclusion arguments establish lower bounds on
the size and explicit matrices establish attainment. A reference
to a later witness table uses only its entries and their direct
certificates. \Cref{sec:witness-certificates} collects the shared
calculations, and \cref{sec:Euler-projections} links the diagrams
to the dimension bounds and witnesses.

The separate obstructions in the two diamonds have antecedents in
\cite{IkramovConjugate,GarciaTener}. The two constructions in
\eqref{eq:coefficient-transfer} preserve every unitary coefficient.
They explain why the transpose and real-spectrum thresholds agree.
The joint obstruction in \cref{thm:gi-uv-full} concerns both tests
on the same matrix. \Cref{sec:ch3-priority-2026} discusses the
relation of these results to earlier work.

\Needspace{7\baselineskip}
\paragraph{How to read the hierarchy and Euler diagrams.}
\label{sec:diagram-reading-key}
An arrow in the hierarchy asserts inclusion. Whether several arrows
give a covering union or an exact intersection requires proof. All comparisons
use matrices of one fixed size in fixed coordinates. The Euler contours
show selected set relations. Class names appear inside the regions
where space permits. Elsewhere a line ends in a dot on the class
boundary. Shape, area, spacing and the number of pieces do not
indicate dimension or connectedness.
An inclusive code such as $\loc{3200|.}$ selects the whole intersection $\QQ\cap\PP$,
whereas a signed region such as
$(\QQ\cap\PP)\setminus\PTO$ also requires nonmembership.
A plotted witness certifies its stated memberships and exclusions.
Witness names use the exact five-digit codes of \cref{sec:witness-code-convention}.
The compact point label omits $W$ and keeps the underline.
In the branch comparisons involving $\UA$ or $\VT$, a single
number in a region gives its minimum matrix size. Repeated numbers
can mark separate pieces of the same region. In other diagrams,
an unmarked visible cell requires a separate existence argument.
The mixed labels in the planar $n=3$ panel of
\cref{fig:Euler-junction-union} use plain one for membership and
underlined zero for exclusion. They select regions. The second panel
is a top view of a three-dimensional model. A point in several
projected discs need not lift to a point shared by the corresponding balls.
Each caption specifies its size range. The diamond figure uses
coordinate equations to label regions, with witnesses and minimum
sizes in \cref{tab:diamond-minima}. The full junction diagrams
use \cref{tab:junction-map,tab:junction-four-witnesses,tab:H-neighbour-patterns,tab:eu-full}
and the local proofs. For any panel, impose its ambient condition
first, then the memberships and exclusions indicated by the contours.
Leave all other tests free. The smallest dimension attained by any
matching code gives the threshold of the region. An empty list
excludes the region in every dimension. See
\cref{cor:catalogue-projection-rule,sec:Euler-projections} for
the proof and applications.

\section{Intersections within the two diamonds}
\label{sec:diamond-intersections}
The hierarchy settles containment between the two arms of each
diamond. Two further questions concern a single matrix. Can it
belong to the parent while admitting neither kind of restricted
witness? If it admits both kinds, can we use the same witness for
the two tests?

Write $(P,S,O,D)$ locally for the parent, the symmetric-unitary arm,
the real orthogonal arm and the distinguished lower class, respectively.
Here the letters denote sets. The matrices implementing the symmetries
will be written explicitly.
\[
\begin{array}{c|cccc}
 & P&S&O&D\\ \hline
 \text{Antiunitary}&\UA&\US&\UO&\PTO\\
 \text{Transpose}&\VT&\VS&\VO&\CSym
\end{array}
\]
Since $D\subseteq S\cap O$ and $S\cup O\subseteq P$, every
nonempty selection of the four classes has an immediate intersection
rule. A selection containing $D$ gives $D$. Otherwise discard $P$
if another class is present. The only intersection left to determine
is $S\cap O$. Thus the six pairwise intersections, four triples and
the fourfold intersection all follow from this one comparison.
The five disjoint regions inside $P$ are
\begin{equation}
 P\setminus(S\cup O),\quad S\setminus O,\quad O\setminus S,\quad
 (S\cap O)\setminus D,\quad D .
 \label{eq:diamond-regions}
\end{equation}
In size one each diamond collapses to its lower class, $\R$ on the
antiunitary side and $\C$ on the transpose side.

\paragraph{How the regions are tested.}
For $B=A^*$ or $B=A^{\mathsf T}$, as appropriate, form
\[
 \mathcal L_B=\{Z:AZ=ZB,\ A^\dagger Z=ZB^\dagger\}.
\]
Test for an invertible element in the full complex space for $P$,
its complex symmetric part for $S$, and its real subspace
$\mathcal L_B\cap M_n(\R)$ for $O$. By \cref{thm:matched-polar}
these tests are exact. The overlap requires two successful tests,
possibly with different solutions. A \emph{common witness} requires
an invertible real symmetric solution. Its polar factor is both
symmetric and orthogonal. In the antiunitary equation this is
precisely the test for $\PTO$. In the transpose equation $\CSym$
requires the particular witness $I$. We return to the distinction
in \cref{prop:diamond-common-witness}.

\paragraph{A construction for both parents.}
For each $d=4,8$ set
\[
 J_0=\begin{pmatrix}0&1\\-1&0\end{pmatrix},\qquad
 F=\begin{pmatrix}0&1\\1&0\end{pmatrix},\qquad Z=\diag(1,-1),
 \qquad \Omega_d=I_{d/2}\otimes J_0 .
\]
Under $A\mapsto LAL^\dagger$ with $L$ unitary, all unitary
witnesses in either equation transform bijectively by
$W\mapsto LWL^{\mathsf T}$. Indeed, both targets transform as
$B\mapsto L^*BL^{\mathsf T}$. For the matrix $L_4$ in the
antiunitary equation and $L_8$ in the transpose equation,
\cref{prop:skew-union-thresholds} gives exactly the witnesses
$z\Omega_d$, $|z|=1$. Put
\begin{equation}
 \Phi_d=\diag(\mathrm i,1,\ldots,1),\qquad
 \Phi_d\Omega_d\Phi_d^{\mathsf T}
   =\diag(\mathrm iJ_0,J_0,\ldots,J_0).
 \label{eq:diamond-phase}
\end{equation}
The new witnesses are still skew-symmetric. No phase makes the
first two blocks simultaneously real. Thus changing one coordinate
by a phase removes the orthogonal witness while preserving the
parent symmetry and the failure of the symmetric test.

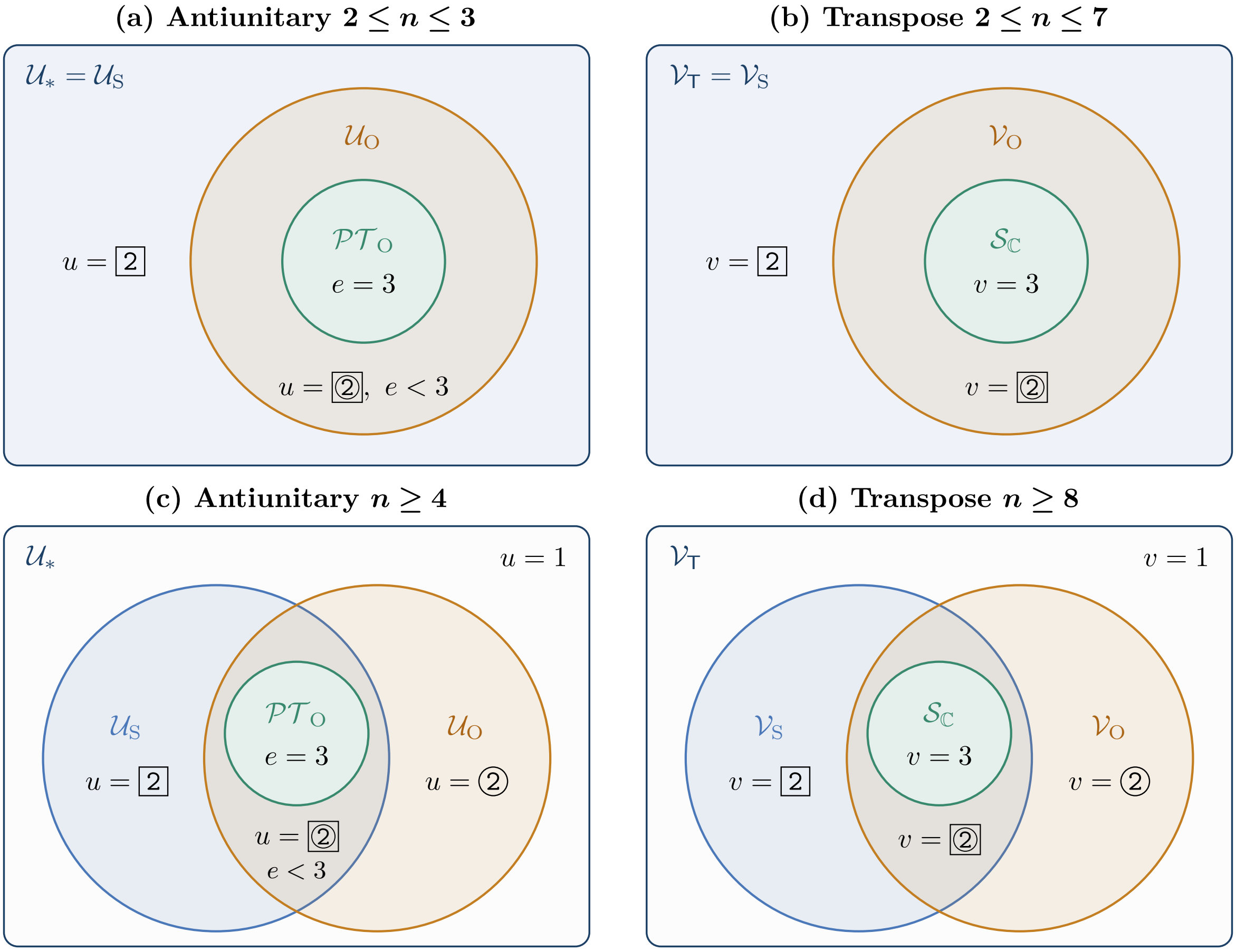
\begin{figure}[!htbp]
\centering
\begin{minipage}[t]{.49\linewidth}
\centering\small\textbf{(a) Antiunitary \(\boldsymbol{2\leq n\leq3}\)}\par\smallskip
\begin{tikzpicture}[x=1cm,y=1cm,every node/.style={inner sep=1.4pt},
 arm/.style={line width=.8pt,fill opacity=.11},
 cell/.style={font=\small,text=black},
 core/.style={draw=eulerJ,fill=eulerJ!13,line width=.8pt}]
\draw[rounded corners=5pt,draw=inkblue,line width=.65pt,fill=eulerR!9]
 (0,0) rectangle (7.34,5.27);
\draw[arm,draw=eulerPT,fill=eulerPT] (4.51,2.56) circle (2.17);
\draw[core] (4.51,2.56) circle (1.02);
\node[anchor=west,text=inkblue] at (.23,4.88) {$\UA=\US$};
\node[cell] at (1.25,2.56) {$u=\sqdepth$};
\node[text=eulerPTO] at (4.51,4.12) {$\UO$};
\node[cell] at (4.51,.98) {$u=\bothdepth,\ e<3$};
\node[text=eulerJ] at (4.51,2.82) {$\PTO$};
\node[cell] at (4.51,2.28) {$e=3$};
\end{tikzpicture}
\end{minipage}\hfill
\begin{minipage}[t]{.49\linewidth}
\centering\small\textbf{(b) Transpose \(\boldsymbol{2\leq n\leq7}\)}\par\smallskip
\begin{tikzpicture}[x=1cm,y=1cm,every node/.style={inner sep=1.4pt},
 arm/.style={line width=.8pt,fill opacity=.11},
 cell/.style={font=\small,text=black},
 core/.style={draw=eulerJ,fill=eulerJ!13,line width=.8pt}]
\draw[rounded corners=5pt,draw=inkblue,line width=.65pt,fill=eulerR!9]
 (0,0) rectangle (7.34,5.27);
\draw[arm,draw=eulerPT,fill=eulerPT] (4.51,2.56) circle (2.17);
\draw[core] (4.51,2.56) circle (1.02);
\node[anchor=west,text=inkblue] at (.23,4.88) {$\VT=\VS$};
\node[cell] at (1.25,2.56) {$v=\sqdepth$};
\node[text=eulerPTO] at (4.51,4.12) {$\VO$};
\node[cell] at (4.51,.98) {$v=\bothdepth$};
\node[text=eulerJ] at (4.51,2.82) {$\CSym$};
\node[cell] at (4.51,2.28) {$v=3$};
\end{tikzpicture}
\end{minipage}\par\medskip
\begin{minipage}[t]{.49\linewidth}
\centering\small\textbf{(c) Antiunitary \(\boldsymbol{n\geq4}\)}\par\smallskip
\begin{tikzpicture}[x=1cm,y=1cm,every node/.style={inner sep=1.4pt},
 arm/.style={line width=.8pt,fill opacity=.11},
 cell/.style={font=\small,text=black},
 core/.style={draw=eulerJ,fill=eulerJ!13,line width=.8pt}]
\draw[rounded corners=5pt,draw=inkblue,line width=.65pt,fill=black!1]
 (0,0) rectangle (7.34,5.27);
\draw[arm,draw=eulerR,fill=eulerR] (2.66,2.36) circle (2.17);
\draw[arm,draw=eulerPT,fill=eulerPT] (4.68,2.36) circle (2.17);
\draw[core] (3.67,2.67) circle (.90);
\node[anchor=west,text=inkblue] at (.23,4.88) {$\UA$};
\node[cell] at (6.64,4.88) {$u=1$};
\node[text=eulerR] at (1.54,2.75) {$\US$};
\node[cell] at (1.54,2.07) {$u=\sqdepth$};
\node[text=eulerPTO] at (5.80,2.75) {$\UO$};
\node[cell] at (5.80,2.07) {$u=\cirdepth$};
\node[cell] at (3.67,1.38) {$u=\bothdepth$};
\node[font=\footnotesize] at (3.67,.95) {$e<3$};
\node[text=eulerJ] at (3.67,2.91) {$\PTO$};
\node[cell] at (3.67,2.39) {$e=3$};
\end{tikzpicture}
\end{minipage}\hfill
\begin{minipage}[t]{.49\linewidth}
\centering\small\textbf{(d) Transpose \(\boldsymbol{n\geq8}\)}\par\smallskip
\begin{tikzpicture}[x=1cm,y=1cm,every node/.style={inner sep=1.4pt},
 arm/.style={line width=.8pt,fill opacity=.11},
 cell/.style={font=\small,text=black},
 core/.style={draw=eulerJ,fill=eulerJ!13,line width=.8pt}]
\draw[rounded corners=5pt,draw=inkblue,line width=.65pt,fill=black!1]
 (0,0) rectangle (7.34,5.27);
\draw[arm,draw=eulerR,fill=eulerR] (2.66,2.36) circle (2.17);
\draw[arm,draw=eulerPT,fill=eulerPT] (4.68,2.36) circle (2.17);
\draw[core] (3.67,2.67) circle (.90);
\node[anchor=west,text=inkblue] at (.23,4.88) {$\VT$};
\node[cell] at (6.64,4.88) {$v=1$};
\node[text=eulerR] at (1.54,2.75) {$\VS$};
\node[cell] at (1.54,2.07) {$v=\sqdepth$};
\node[text=eulerPTO] at (5.80,2.75) {$\VO$};
\node[cell] at (5.80,2.07) {$v=\cirdepth$};
\node[cell] at (3.67,1.34) {$v=\bothdepth$};
\node[text=eulerJ] at (3.67,2.91) {$\CSym$};
\node[cell] at (3.67,2.39) {$v=3$};
\end{tikzpicture}
\end{minipage}
\caption{Internal regions of the antiunitary and transpose diamonds.
The frame is the parent. Blue and amber mark the symmetric and
orthogonal arms. Green marks the distinguished subclass. The equations
give exact coordinate values. In the top row the symmetric arm fills
the frame. Below it the two additional regions are the orthogonal
arm alone and the part of the parent outside both arms.
The transpose panels impose no membership in $\GG$.
\Cref{tab:diamond-minima} gives a witness for each region.}
\label{fig:Euler-diamonds}
\end{figure}

\Cref{fig:Euler-diamonds} shows the regions before the individual
proofs. Every witness below retains its full code on adjoining
distinct real scalars outside its spectrum, by the block argument
in \cref{thm:hierarchy-complete}.

\FloatBarrier

\subsection{The antiunitary diamond}
\label{sec:diamond-U}
\begin{proposition}[The five antiunitary regions]
\label{prop:diamond-U}
The following equalities hold precisely in the indicated sizes.
\begin{align}
 \UA=\US\cup\UO &\iff n\leq3,\\
 \US\cap\UO=\UO &\iff n\leq3,\\
 \US\cap\UO=\PTO &\iff n=1 .
\end{align}
In the order of \eqref{eq:diamond-regions} the minimum sizes are
$4,2,4,2,1$. Each region persists in every larger size.
\end{proposition}
\begin{proof}
\emph{Lower bounds.}
The scalar case excludes all regions except $\PTO$.
Through size three $\UA=\US$ by \cref{thm:hierarchy-complete}, so
neither the parent alone nor the orthogonal arm alone can occur.

\emph{The nested range.}
The identity belongs to $\PTO$. In size two the matrix
$\wmat{003S|S}=\left(\begin{smallmatrix}\mathrm i&1\\0&-\mathrm i\end{smallmatrix}\right)$
is in $\US$ and has no invertible real conjugation witness, by
\cref{prop:intertwiner-asymmetry}. In the other region take
$\wmat{013B|B}=J_0+\mathrm iZ$. As shown in
\cref{ex:negative-square,ex:fullcode-At}, this matrix belongs to
$\US$ and admits the orthogonal coefficient $J_0$. Every invertible real
coefficient is $tJ_0$ with $t\in\R\setminus\{0\}$ and square $-t^2I$.
Thus it cannot admit a real parity. In particular the double
frame in $u$ does not determine $e=3$.

\emph{The two new regions at size four.}
The block $L_4=\wmat{013O|B}$ in \eqref{eq:UA-minus-without-plus}
lies in $\UO\setminus\US$. Its change of coordinates in
\eqref{eq:diamond-phase} gives
\begin{equation}
 \wmat{0011|B}=\Phi_4L_4\Phi_4^\dagger=
 \begin{pmatrix}
 1+\mathrm i&0&\mathrm i&0\\
 0&1-\mathrm i&0&1\\
 \mathrm i&0&2&1\\
 0&-1&-1&2
 \end{pmatrix}
 \in\UA\setminus(\US\cup\UO).
 \label{eq:diamond-U-parent}
\end{equation}
To check the other digits, write $A=\wmat{0011|B}=X+\mathrm iY$.
The nonreal spectrum and membership in $\mathcal J$ are inherited
from $L_4$ by unitary similarity. Since $\tr(Y^3)=3$, the real
matrix $Y$ cannot be similar to $-Y$, excluding $\EE$.
The involution $O=\diag(1,1,1,-1)$ satisfies $AO=OA^{\mathsf T}$
and certifies both transpose arms. Membership in $\JO$ would then
force $\UO$ by the orthogonal product rule in
\cref{sec:intertwiner-comparison}. Thus $j=1$.
\end{proof}

\subsection{The transpose diamond}
\label{sec:diamond-V}
\begin{proposition}[The five transpose regions]
\label{prop:diamond-V}
The corresponding equalities for transposition are
\begin{align}
 \VT=\VS\cup\VO &\iff n\leq7,\\
 \VS\cap\VO=\VO &\iff n\leq7,\\
 \VS\cap\VO=\CSym &\iff n=1 .
\end{align}
In the order of \eqref{eq:diamond-regions} the minimum sizes are
$8,2,8,2,1$. Each region persists in every larger size.
\end{proposition}
\begin{proof}
\emph{Lower bounds.}
All scalars are symmetric. Through size seven, Garcia and Tener's
equality $\VT=\VS$ \cite[Corollary~2.3]{GarciaTener} excludes the
two regions outside $\VS$. For a direct proof of the small
skew-Hamiltonian reduction see \cref{lem:small-skew-hamiltonian}.

\emph{The nested range.}
The identity is complex symmetric. In size two, $\wmat{003S|S}$
also separates $\VS$ from $\VO$. The real and imaginary parts
$E_{12}$ and $Z$ would require a real orthogonal transpose witness
to commute with $Z$ and intertwine $E_{12}$ with $E_{21}$.
No diagonal sign matrix does so. The matrix
$\wmat{233B|B}=N_2=E_{12}$
has the exchange witness $F$ in both arms and is nonsymmetric.
Here $N_2^2=0$ with $N_2\ne0$, real parity is $I$, and $F$ also
implements the adjoint.

\emph{The two new regions at size eight.}
Recall $L_8=\wmat{032B|O}$ from \cref{prop:skew-union-thresholds}.
It is $B_{16}$ in \cref{tab:optimal-separators} and lies in
$\VO\setminus\VS$. Equation~\eqref{eq:diamond-phase} gives
\begin{equation}
 \wmat{031B|1}=\Phi_8L_8\Phi_8^\dagger
     \in\VT\setminus(\VS\cup\VO).
 \label{eq:diamond-V-parent}
\end{equation}
The spectrum is unchanged. Since $L_8$ is real, the coefficient
$\Phi_8\Phi_8^{\mathsf T}=\diag(-1,1,\ldots,1)$ is a real orthogonal
parity. Thus $e=3$ and $u=\bothdepth$. Unitary similarity preserves
$\mathcal J$, but $\JO$ together with $\UO$ would force $\VO$.
This proves the code and attains the lower bound.
\end{proof}

\subsection{Minimum sizes and the meaning of the overlap}
\label{sec:diamond-comparison}
\Cref{tab:diamond-minima} gives all five regions inside each parent.
The conditions in the first column are local to one diamond. Each
entry in the other columns is one representative, with all other
memberships fixed by its code.
\begin{table}[!htbp]
\centering\small
\caption{Sharp minimum sizes and witnesses for \cref{fig:Euler-diamonds}.
Brackets give the base size. The endpoint in the antiunitary column
is recognized by $e=3$, while the transpose endpoint has $v=3$.}
\label{tab:diamond-minima}
\setlength{\tabcolsep}{5pt}\renewcommand{\arraystretch}{1.36}
\begin{tabular*}{\linewidth}{@{\extracolsep{\fill}}lclcl@{}}
\toprule
&\multicolumn{2}{c}{Antiunitary}&\multicolumn{2}{c}{Transpose}\\
\cmidrule(lr){2-3}\cmidrule(l){4-5}
Region & Condition & Witness & Condition & Witness\\\midrule
$P\setminus(S\cup O)$ & $u=1$ & $\wcode{0011|B}\,[4]$ & $v=1$ & $\wcode{031B|1}\,[8]$\\
$S\setminus O$ & $u=\sqdepth$ & $\wcode{003S|S}\,[2]$ & $v=\sqdepth$ & $\wcode{003S|S}\,[2]$\\
$O\setminus S$ & $u=\cirdepth$ & $\wcode{013O|B}\,[4]$ & $v=\cirdepth$ & $\wcode{032B|O}\,[8]$\\
$(S\cap O)\setminus D$ & $u=\bothdepth,\ e<3$ & $\wcode{013B|B}\,[2]$ & $v=\bothdepth$ & $\wcode{233B|B}\,[2]$\\
$D$ & $e=3$ & $\wcode{633B|3}\,[1]$ & $v=3$ & $\wcode{633B|3}\,[1]$\\
\bottomrule
\end{tabular*}
\end{table}
\FloatBarrier

The numbers of nonempty internal regions are $1,3,5$ in the scalar, nested and
incomparable regimes, respectively. The same numbers count distinct
positive intersections of nonempty selections of the four labels.
Indeed the only possible sets are $P,S,O,S\cap O,D$.
In the nested range $P=S$ and $S\cap O=O$, and after the split
the five regions separate all five sets. The parent exterior is
a separate question. The scalar $[\mathrm i]$ lies outside $\UA$.
Within $\GG$, the first exclusion occurs at three, witnessed by
$\wmat{3200|S}$ in \eqref{eq:UA-PT-separation-three}. The exterior
of $\VT$ also first occurs at three, witnessed by
$\wmat{130B|-}=E_{12}+2E_{23}$ in \cref{ex:short-orbit-words}.
The lower bounds follow from $\UA=\GG$ and $\VT=M_n(\C)$ for
$n\leq2$.

\begin{proposition}[Separate witnesses and a common witness]
\label{prop:diamond-common-witness}
Let $B=A^*$ or $B=A^{\mathsf T}$ and fix a real orthogonal
solution $O$ of $AO=OB$.
The matrix $A$ belongs to both arms exactly when some unitary
$W$ commuting with $A$ satisfies
\begin{equation}
 WO=O^{\mathsf T}W^{\mathsf T}.
 \label{eq:diamond-commutant}
\end{equation}
A common witness exists exactly when $W$ can be taken real.
For a unitarily irreducible $A$, membership in both arms always
gives a common witness.

In the antiunitary diamond the common-witness class is $\PTO$.
In the transpose diamond, requiring a common witness is equivalent
to the existence of a real orthogonal involution implementing
transposition. Write $\mathcal W$ locally for this set of matrices.
Its precise position is
\[
\begin{array}{c|l}
 n=1 & \CSym=\mathcal W=\VS\cap\VO,\\
 2\leq n\leq3 & \CSym\subsetneq\mathcal W=\VS\cap\VO,\\
 n\geq4 & \CSym\subsetneq\mathcal W\subsetneq\VS\cap\VO .
\end{array}
\]
\end{proposition}
\begin{proof}
If $U$ is any unitary witness, then $W=UO^{\mathsf T}$ commutes
with $A$. Conversely $U=WO$ works for any commuting unitary $W$.
Equation~\eqref{eq:diamond-commutant} expresses symmetry of $U$,
and $U$ is real exactly when $W$ is real. A commuting unitary also
commutes with $A^\dagger$. If $A$ is unitarily irreducible,
the spectral subspaces of $W$ force it to be scalar. Symmetry
of $WO$ then gives symmetry of $O$ itself. In particular every
member of $(\US\cap\UO)\setminus\PTO$ is unitarily reducible.

A real orthogonal matrix is symmetric exactly when its square
is $I$. This proves the antiunitary assertion. On the transpose
side, $I$ works for a complex-symmetric matrix, while the
nonsymmetric $N_2$ admits $F$. The latter example extends by
disjoint real scalars.

\emph{Lower bound for the failure of a common transpose witness.}
By the real orthogonal normalization in \eqref{eq:JO-normalized-count-types},
we may split $A$ by real orthogonal similarity as $A_+\oplus A_-$.
On the first block we already have an orthogonal involution.
On the second we have a real skew-symmetric orthogonal coefficient
of size $2m$. For $n\leq3$ the only nonempty possibility is
$2m=2$. The equation $A_-J_0=J_0A_-^{\mathsf T}$ forces $A_-$
to be scalar by comparing its four entries. Replacing $J_0$ by
$I_2$ and reassembling the blocks gives the required common witness.

\emph{Sharpness.}
In size four put
\begin{equation}
 \begin{aligned}
 X&=F\otimes I_2+J_0\otimes Z,&
 Y&=Z\otimes I_2+J_0\otimes F,\\
 A&=\wmat[2]{233B|B}=X+\mathrm iY,& O_0&=I_2\otimes J_0 .
 \end{aligned}
 \label{eq:diamond-V-separate}
\end{equation}
Here $AO_0=O_0A^{\mathsf T}$, so $A\in\VO\subseteq\VS$ at this
size. Any real orthogonal transpose witness $O$ satisfies
$XO=OX^{\mathsf T}$ and $YO=OY^{\mathsf T}$ and the corresponding
equations with each real matrix transposed. Hence $O$ commutes with
$F\otimes I_2,Z\otimes I_2$ and anticommutes with
$J_0\otimes Z,J_0\otimes F$. The first pair forces $O=I_2\otimes R$.
The second gives $RZ=-ZR$ and $RF=-FR$, whence
$R=\pm J_0$ by orthogonality. Neither witness is symmetric.
A common witness in a disjoint scalar extension would restrict to
one here, proving strictness for all $n\geq4$.

For the other digits, the three matrices $F,Z,J_0$ anticommute
pairwise, with squares $I_2,I_2,-I_2$. Thus
$X^2=Y^2=XY+YX=0$ and $A^2=0$ with $A\ne0$. The matrix
$\mathcal P=F\otimes F$ is an orthogonal parity, and
$\mathcal P O_0=-F\otimes Z$ is a symmetric orthogonal adjoint
witness. This proves the displayed code. In particular $N_2$ and
\eqref{eq:diamond-V-separate}, padded to the same size if necessary,
have identical five-digit codes and different answers to the
common-witness question. The code records independent existence.
\end{proof}

\begin{proposition}[A structural test on the skew block]
\label{prop:diamond-pairing}
Suppose $A$ admits a real orthogonal witness. Normalize it as in
\eqref{eq:JO-normalized-count-types} and write $A=A_+\oplus A_-$
in the resulting real orthonormal basis. The two coefficients are
$S_+=\diag(I_p,-I_q)$ and $\mathfrak J_m$, respectively.
For either equation, membership in both arms is equivalent to
the corresponding unitary similarity on the second block alone.
\begin{equation}
 \begin{array}{ll}
 A_-\sim_u B\oplus B^* & \text{for conjugation},\\
 A_-\sim_u B\oplus B^{\mathsf T} & \text{for transposition},
 \end{array}
 \qquad B\in M_m(\C).
 \label{eq:diamond-paired-block}
\end{equation}
The condition is vacuous for $m=0$. The change of basis in
\eqref{eq:diamond-paired-block} tests the symmetric-unitary arm only.
The orthogonal witness was obtained in the original real coordinates.
\end{proposition}
\begin{proof}
First we show that a symmetric unitary witness on the whole matrix
implies one on $A_-$ even if the spectra of the two summands overlap.
For an invertible symmetric solution $T$ of both matched equations
\eqref{eq:matched-linear} add $t(S_+\oplus0)$. For all but finitely
many $t$ the result and its leading block are invertible. The full
determinant is nonzero at zero and the leading determinant has
nonzero leading coefficient. Write the resulting blocks as $T_{ij}$.
Then
\[
 T_{22}-T_{21}T_{11}^{-1}T_{12}
\]
is invertible and symmetric. It satisfies both matched equations
for $A_-$. Indeed, if $B=B_+\oplus B_-$ is the target, then
\[
 A_-T_{21}T_{11}^{-1}T_{12}
 =T_{21}B_+T_{11}^{-1}T_{12}
 =T_{21}T_{11}^{-1}A_+T_{12}
 =T_{21}T_{11}^{-1}T_{12}B_- .
\]
Replacing $A_\pm,B_\pm$ by their adjoints gives the second equation.
Polar normalization gives the desired witness. Conversely take
the direct sum with $S_+$. If one block is absent the reduction
is immediate.

On the skew block let $\Theta=\mathfrak J_m K$ and let $C$
be the antiunitary involution given by a symmetric unitary witness.
Both take $A_-$ to itself in the conjugation case and to its adjoint
in the transpose case. Thus $T=C\Theta$ is unitary and commutes with
$A_-$ and $A_-^\dagger$. Since $\Theta^2=-I$ and $C^2=I$,
\[
 \Theta T\Theta^{-1}=-T^{-1}.
\]
If $Tx=\lambda x$, antilinearity gives
$-T^{-1}\Theta x=\lambda^*\Theta x$. Since $|\lambda|=1$,
$T\Theta x=-\lambda\Theta x$. Applying this in both directions gives
$\Theta\ker(T-\lambda I)=\ker(T+\lambda I)$.
Choose one eigenspace from each pair and let $L$ be their orthogonal
sum. Then $L$ reduces $A_-$ and $\Theta L=L^\perp$. In a basis
$e_1,\ldots,e_m,-\Theta e_1,\ldots,-\Theta e_m$ from an orthonormal
basis of $L$, the first block $B$ determines the second as $B^*$
or $B^{\mathsf T}$, respectively. This follows by applying $\Theta$
to $A_-e_j$ or $A_-^\dagger e_j$. Conversely, on either displayed
sum the block exchange $\left(\begin{smallmatrix}0&I_m\\ I_m&0\end{smallmatrix}\right)$
is a symmetric unitary witness. Unitary
congruence transports it back.
\end{proof}

\paragraph{Parameter dimensions of the overlaps.}
Put $h=\lfloor n^2/4\rfloor$. The minimum sizes in
\cref{tab:diamond-minima} answer a different question from the
number of real parameters at fixed $n$. In fact
\begin{equation}
 \dim_{\R}(\US\cap\UO)=n^2+h,\qquad
 \dim_{\R}(\VS\cap\VO)=n(n+1)+h .
 \label{eq:diamond-overlap-dimensions}
\end{equation}
For the first equality use $\PTO\subseteq\US\cap\UO\subseteq\UO$
and \cref{thm:JO-dimension}. For the second, the balanced
involutory witnesses already attain the dimension of $\VO$ by
the same theorem, and each is a common witness. Thus each overlap
has the full dimension of its orthogonal arm. The part of the
antiunitary overlap outside $\PTO$ has strictly smaller dimension
when nonempty, by the noninvolutory bound of that theorem. Likewise, $(\VS\cap\VO)\setminus\mathcal W$ has strictly smaller
dimension when nonempty. Since $\dim_{\R}\CSym=n(n+1)$, the
transpose overlap outside $\CSym$ has full dimension for $n\geq2$,
already within $\mathcal W$.

\begin{corollary}[All transpose regions with a positive diagonal metric]
\label{cor:diamond-V-positive}
Restricting to $\QD\cap\PTO$ leaves every minimum in the transpose
column of \cref{tab:diamond-minima} unchanged. In particular, all
five regions already occur with unbroken orthogonal-parity PT symmetry.
\end{corollary}
\begin{proof}
Restriction cannot lower any minimum. For the endpoint take $[1]$.
For both arms outside the endpoint and for the symmetric arm alone,
respectively, take
\[
 \wmat{433B|B}=\begin{pmatrix}0&1\\4&0\end{pmatrix},\qquad
 \wmat{431B|S}=\begin{pmatrix}0&\mathrm i\\-2\mathrm i&1\end{pmatrix}.
\]
Their metrics are $\diag(4,1)$ and $\diag(2,1)$, and their parities
are $I$ and $Z$. The exchange $F$ works for adjoint and transpose
on the first matrix. In the second, either real orthogonal equation
would require diagonal signs by the distinct real diagonal entries.
The unequal off-diagonal magnitudes preclude this. At size two
$\VT=\VS=M_2(\C)$ and $\GG=\mathcal J$, as required.

For the last two regions put $R=\diag(1,2)$ and form real matrices
\begin{equation}
 \begin{gathered}
 B=\begin{pmatrix}F&R\\R&0_2\end{pmatrix},\qquad
 C=\diag(J_0,2J_0),\qquad T=I_4\otimes R,\\
 A=\wmat{432B|O}
   =T^{-1}(B\otimes I_2+C\otimes J_0)T
   =B\otimes I_2+C\otimes(5J_0+3F)/4 .
 \end{gathered}
 \label{eq:diamond-V-positive}
\end{equation}
The middle matrix in the similarity is real symmetric. Thus $T^2$
is a positive diagonal metric and $I$ is a parity. The nonzero
skew part shows $A\notin\HH$. Direct multiplication using
$FJ_0=-J_0F$ gives $A\Omega_8=\Omega_8 A^{\mathsf T}$.

We prove that every unitary transpose witness is a phase multiple
of $\Omega_8$. The quotient of any two such witnesses commutes with
$A$ and $A^{\mathsf T}=A^\dagger$. It suffices to prove that their
joint commutant is scalar. A commuting matrix commutes with
\[
 H=B\otimes I_2+\tfrac54 C\otimes J_0,\qquad
 K_0=\tfrac34 C\otimes F,
\]
the symmetric and skew parts of $A$. The two eigenvalues of $K_0^2$
separate the two four-dimensional blocks, so write the commuting
matrix as $\diag(W_1,W_2)$. The off-diagonal blocks of $H$ give
$W_1(R\otimes I_2)=(R\otimes I_2)W_2$ and the reverse equation.
Consequently both commute with $R^2\otimes I_2$, hence with
$R\otimes I_2$, and $W_1=W_2$. The lower diagonal block of $H$
forces their common value to commute with $J_0\otimes J_0$,
then the upper block forces commutation with $F\otimes I_2$.
Commuting with $R^2\otimes I_2$ and $F\otimes I_2$ gives
$W_1=I_2\otimes W$. Now $H$ and $K_0$ require $W$ to commute
with $J_0$ and $F$, so $W$ is scalar.

Thus $A\in\VO\setminus\VS$. Its adjoint and transpose equations
coincide, giving $j=2$. Finally
$\wmat{431B|1}=\Phi_8 A \Phi_8^\dagger$ keeps the metric $T^2$ since
the two diagonal matrices commute. Its orthogonal parity is
$\Phi_8\Phi_8^{\mathsf T}$. Equation~\eqref{eq:diamond-phase} excludes
both transpose arms, and $\UO$ then excludes $\JO$ by the product
rule. Unitary similarity retains $\mathcal J$. This realizes the
last region at eight.
\end{proof}

Each diamond compares two restrictions on a single equation. We
next follow all the arrows that meet at a class, including those
that connect different branches.

\section{Hierarchy junctions}
\label{sec:examples-computation}
\label{sec:hierarchy-junctions}
At a class with several incoming arrows we ask whether the
immediate subclasses cover it. At a class with several outgoing
arrows we ask whether the immediate superclasses intersect in
exactly that class. We use the arrows drawn in \cref{fig:hierarchy}
in every size. This keeps the questions fixed even when small
dimensions introduce additional inclusions or equalities.
At the two junctions with four neighbours, we first ask about
the union or intersection of all four. We also give the minimum size
of every membership pattern there. The proofs of those minima
follow the pairwise results in \cref{sec:joint-junction-proofs}.

\begin{table}[!htbp]\centering\small
\caption{All eleven junctions of \cref{fig:hierarchy}. The third column
gives the first size of strict containment, which then persists.
The first six rows test unions and the last five test intersections.
Each displayed class may use its own witness.}
\label{tab:junction-map}
\renewcommand{\arraystretch}{1.16}
\begin{tabular*}{\linewidth}{@{\extracolsep{\fill}}llrl@{}}
\toprule
Class & Comparison & First gap & Proof\\\midrule
$\GG$ & $\supseteq\RR\cup\EE\cup\mathcal J\cup\UA$ & 3 & \cref{prop:hierarchy-union-gap}\\
$\EE$ & $\supseteq\PP\cup\UO$ & 2 & \cref{prop:junction-real-two}\\
$\UA$ & $\supseteq\US\cup\UO$ & 4 & \cref{prop:diamond-U}\\
$\VT$ & $\supseteq\VS\cup\VO$ & 8 & \cref{prop:diamond-V}\\
$\US$ & $\supseteq\HH\cup\PTO$ & 2 & \cref{prop:hierarchy-UA-union-gap}\\
$\VS$ & $\supseteq\HH\cup\CSym$ & 2 & \cref{prop:junction-VS}\\\midrule
$\UO$ & $\subseteq\EE\cap\UA$ & 2 & \cref{prop:junction-real-two}\\
$\HH$ & $\subseteq\QD\cap\JS\cap\US\cap\VS$ & 2 & \cref{prop:hierarchy-H-common-gap}\\
$\PTO$ & $\subseteq\PP\cap\US\cap\UO$ & 4 & \cref{prop:hierarchy-PT-US-gap}\\
$\CSym$ & $\subseteq\VS\cap\VO$ & 2 & \cref{prop:diamond-V}\\
$\RSym$ & $=\HH\cap\CSym\cap\PTO$ & never & \cref{prop:hierarchy-real-symmetric-gap}\\
\bottomrule
\end{tabular*}
\end{table}
\FloatBarrier
The six unions and five intersections exhaust the vertices with
more than one arrow in the same direction. Three comparisons are
internal to the diamonds and were proved in
\cref{sec:diamond-intersections}. We treat the other eight below.
In particular $\VT$ is a second top class alongside $\CC$ in
the diagram. The scalar $[\mathrm i]$ lies in $\VT\setminus\CC$,
so the transpose branch contributes no fifth term to the union
inside $\GG$. Even adding $\GG\cap\VT$ would leave the exterior
witness below uncovered.

\subsection{Do the main sequence and three branches cover \texorpdfstring{$\GG$}{G}?}
\begin{proposition}[A region of $\GG$ outside $\RR$ and the three branches]
\label{prop:hierarchy-union-gap}
The exact dimension-dependent relation is
\begin{equation}
 \RR\cup\EE\cup\mathcal J\cup\UA
 \begin{cases}
 =\GG,&n\leq2,\\
 \subsetneq\GG,&n\geq3.
 \end{cases}
 \label{eq:hierarchy-union-gap}
\end{equation}
\end{proposition}
\FloatBarrier
% A leader ends on a class boundary. Arrows remain available for witnesses.
\newcommand{\EulerLink}[1]{%
  \draw[draw=inkblue,line width=.5pt,
    preaction={draw=white,opacity=.85,line width=1.35pt}]
    (euler-label) -- (#1);
  \filldraw[fill=inkblue,draw=white,line width=.27pt] (#1) circle[radius=1.13pt];}
\newcommand{\EulerTag}[4][\footnotesize]{%
  \node[font=#1,text=black,inner sep=.9pt,outer sep=0pt,
        rounded corners=1.2pt,fill=white,fill opacity=.89,text opacity=1]
    (euler-label) at (#3) {$#2$};
  \EulerLink{#4}}

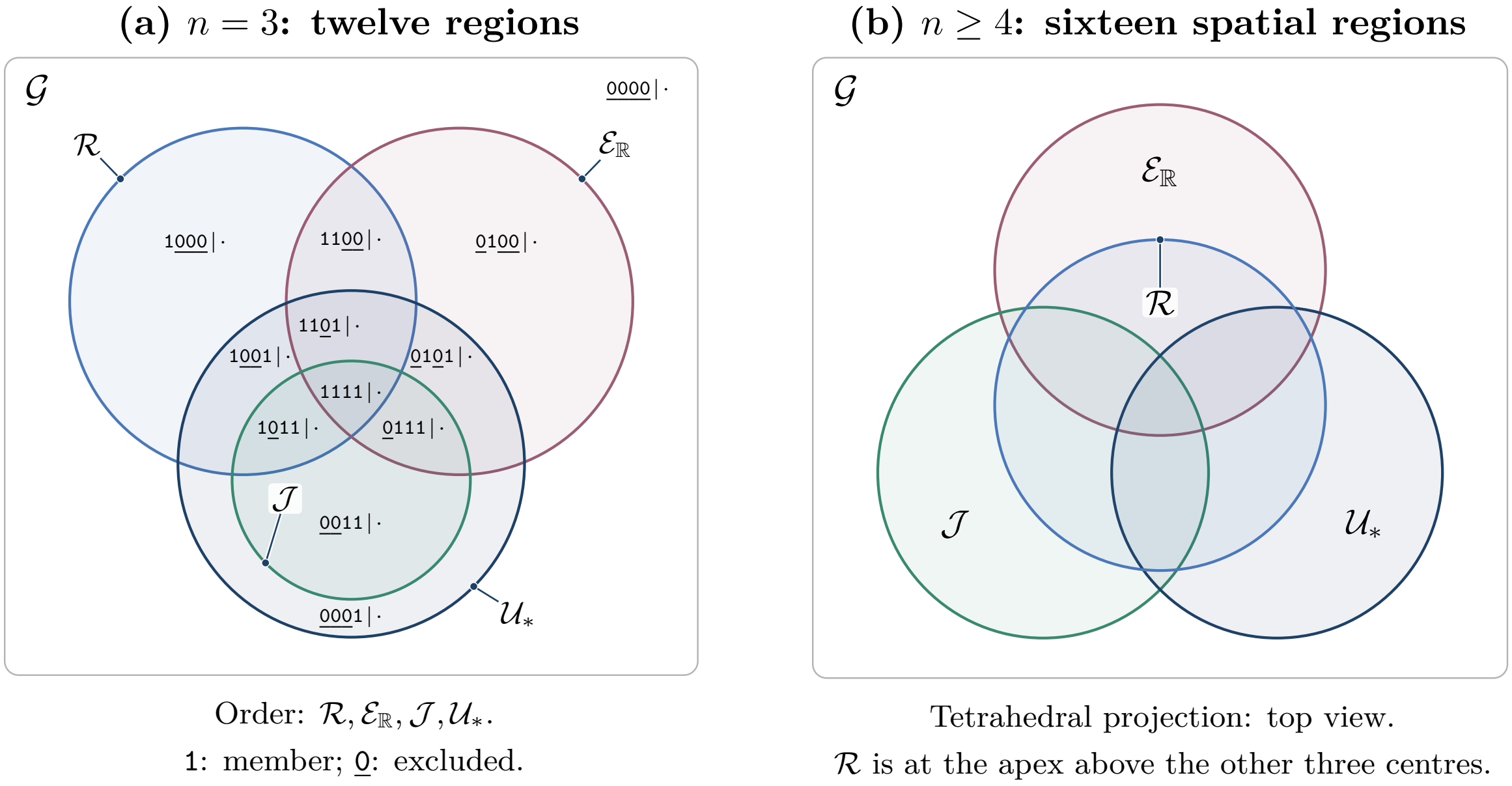
\begin{figure}[!htbp]
\centering
\begin{minipage}[t]{.48\textwidth}
\centering\textbf{(a) $n=3$: twelve regions}\par\smallskip
\begin{tikzpicture}[x=1.1cm,y=1.1cm,every node/.style={text=black},
 branch/.style={line width=.8pt,fill opacity=.075},
 region/.style={font=\tiny,inner sep=0pt}]
\path[use as bounding box] (-3.2,-2.75) rectangle (3.2,2.95);
\draw[black!30,rounded corners=4pt,line width=.45pt] (-3.2,-2.75) rectangle (3.2,2.95);
\draw[branch,draw=eulerR,fill=eulerR] (-1,.7) circle (1.6);
\draw[branch,draw=eulerER,fill=eulerER] (1,.7) circle (1.6);
\draw[branch,draw=inkblue,fill=inkblue] (0,-.8) circle (1.6);
\draw[branch,draw=eulerJ,fill=eulerJ] (0,-.95) circle (1.1);
\EulerTag{\RR}{-2.44,2.15}{-2.13137,1.83137}
\EulerTag{\EE}{2.44,2.15}{2.13137,1.83137}
\EulerTag{\mathcal J}{-0.61,-1.12}{-0.79127,-1.71412}
\EulerTag{\UA}{1.55,-2.19}{1.13137,-1.93137}
\node at (-2.9,2.65) {$\GG$};
\node[region] at (2.65,2.65) {$\pcode{0000|.}$};
\node[region] at (-1.44,1.24) {$\pcode{1000|.}$};
\node[region] at (1.44,1.24) {$\pcode{0100|.}$};
\node[region] at (0,-2.22) {$\pcode{0001|.}$};
\node[region] at (0,1.26) {$\pcode{1100|.}$};
\node[region] at (-.84,.18) {$\pcode{1001|.}$};
\node[region] at (.84,.18) {$\pcode{0101|.}$};
\node[region] at (0,-1.36) {$\pcode{0011|.}$};
\node[region] at (-.2,.46) {$\pcode{1101|.}$};
\node[region] at (-.58,-.48) {$\pcode{1011|.}$};
\node[region] at (.58,-.48) {$\pcode{0111|.}$};
\node[region] at (0,-.14) {$\pcode{1111|.}$};
\end{tikzpicture}
\par\smallskip{\footnotesize Order: $\RR,\EE,\mathcal J,\UA$.\\
$\bcode1$: member; $\ecode0$: excluded.}
\end{minipage}\hfill
\begin{minipage}[t]{.48\textwidth}
\centering\textbf{(b) $n\geq4$: sixteen spatial regions}\par\smallskip
\begin{tikzpicture}[x=.84cm,y=.84cm,every node/.style={text=black},
 branch/.style={line width=.8pt,fill opacity=.075}]
\path[use as bounding box] (-4.2,-3.3) rectangle (4.2,4.2);
\draw[black!30,rounded corners=4pt,line width=.45pt] (-4.2,-3.3) rectangle (4.2,4.2);
% Orthographic view from the R vertex of a regular tetrahedron.
% Edge length 2 sqrt(2), ball radius 2, projected base radius sqrt(8/3).
\draw[branch,draw=eulerER,fill=eulerER] (0,1.632993) circle (2);
\draw[branch,draw=eulerJ,fill=eulerJ] (-1.414214,-.816497) circle (2);
\draw[branch,draw=inkblue,fill=inkblue] (1.414214,-.816497) circle (2);
\draw[branch,draw=eulerR,fill=eulerR] (0,0) circle (2);
\EulerTag[\small]{\RR}{0,1.24}{0,2}
\node[font=\small] at (0,2.82) {$\EE$};
\node[font=\small] at (-2.48,-1.44) {$\mathcal J$};
\node[font=\small] at (2.48,-1.44) {$\UA$};
\node at (-3.8,3.8) {$\GG$};
\end{tikzpicture}
\par\smallskip{\footnotesize Tetrahedral projection: top view.\\
$\RR$ is at the apex above the other three centres.}
\end{minipage}
\caption{Dimension-dependent views of the junction at $\GG$.
Panel (a) is an exact Euler diagram at $n=3$, where
$\mathcal J\subsetneq\UA$: each mixed code labels one of the twelve
nonempty regions. Panel (b) projects four balls centred at the vertices
of a regular tetrahedron, with the $\RR$ centre projected to the middle.
All sixteen spatial membership regions occur for $n\geq4$; the overlapping
discs are not a planar sixteen-region Euler diagram.
Witnesses and sharp minimum dimensions are collected in
\cref{tab:junction-four-witnesses,thm:junction-sixteen}.}
\label{fig:Euler-junction-union}
\end{figure}
\FloatBarrier

\begin{proof}
The main sequence below $\GG$ and the three branches all lie in $\GG$. For $n\leq2$ we have
$\mathcal J=\GG$, so the union fills the general class.
For $n=3$, put
\[
 \wmat{030B|-}=\begin{pmatrix}1&1&1\\-1&2&1\\-1&-1&3\end{pmatrix}.
\]
Define
\begin{equation}
 \wmat{0000|-}=
 \begin{pmatrix}
 2-2\mathrm i&2&2\\
 -2\mathrm i&4+2\mathrm i&1+\mathrm i\\
 -2-2\mathrm i&4\mathrm i&6
 \end{pmatrix}.
 \label{eq:junction-four-exterior}
\end{equation}
Writing $V=\diag(1,\mathrm i,1+\mathrm i)(I+\mathrm iE_{12})$,
where $E_{12}$ is the matrix unit, direct multiplication gives
$\wmat{0000|-}=2V\wmat{030B|-}V^{-1}$ with the real $\wmat{030B|-}$ displayed above.
Thus $\wmat{0000|-}\in\GG$, while
\begin{equation}
 \begin{gathered}
 \chi_{\wmat{0000|-}}(t)=(t-4)\bigl((t-4)^2+8\bigr),\\
 \tr((\wmat{0000|-})^2(\wmat{0000|-})^\dagger)=556+68\mathrm i,
 \qquad \tr\bigl((\operatorname{Im}\wmat{0000|-})^3\bigr)=24.
 \end{gathered}
 \label{eq:junction-four-certificates}
\end{equation}
Here $\operatorname{Im}$ denotes the entrywise imaginary part.
The nonreal pair $4\pm2\sqrt2\mathrm i$ excludes $\RR$.
The nonreal mixed trace excludes $\UA$ by \eqref{eq:UA-trace}.
It also excludes $\mathcal J$: unitary similarity to the adjoint
would make $\tr(A^2A^\dagger)=\tr((A^\dagger)^2A)$, which is
its complex conjugate by cyclicity. The nonzero odd trace of the
imaginary part excludes $\EE$: a real invertible witness would imply
$YS=-SY$ for $Y=\operatorname{Im}\wmat{0000|-}$, hence
$\tr(Y^3)=-\tr(Y^3)=0$. To check the last slot, put
$C_A=AA^\dagger-A^\dagger A$. Transposition takes this matrix to
$-C_A^{\mathsf T}$, so $\VT$ requires $\tr C_A^3=0$. Direct
multiplication gives $\tr C_A^3=15792$ for $A=\wmat{0000|-}$.
Thus this example misses $\VT$ as well. In particular
\[
 \wmat{0000|-}\in\GG\setminus
 (\RR\cup\EE\cup\mathcal J\cup\UA).
\]
Adjoining distinct real scalars greater than $6$ preserves the
nonreal pair, adds only real terms to the mixed trace, and leaves
the imaginary cube trace unchanged. This proves strictness in
every $n\geq3$.
\end{proof}

\Needspace{15\baselineskip}
\paragraph{The sixteen patterns for the four tests at $\GG$.}
The covering question asks when the region outside all four
classes in \cref{fig:Euler-junction-union} is empty. To describe
the entire diagram, record membership in $\RR,\EE,\mathcal J,\UA$
in this order. Each indicator specifies only membership or
exclusion. The indicators leave the branch depths and the
transpose tests unspecified. Their possible values may depend
on the four recorded memberships. For example,
$D_n=\diag(1,\ldots,n)$ belongs to all four classes, whereas
\eqref{eq:junction-four-exterior} supplies the exterior witness.

We give the sharp sizes here and prove them in
\cref{sec:four-chain-classification} using the witnesses from the
branch comparisons and the four singleton constructions.

\begin{theorem}[Complete sixteen-pattern classification and singleton minima]
\label{thm:junction-sixteen}
Inside $\GG$, the singleton-only sectors of
$\RR,\EE,\mathcal J,\UA$ have sharp minimum dimensions
$3,3,4,3$, respectively. Every one of the sixteen Boolean patterns
in \cref{tab:junction-four-witnesses} occurs exactly from its listed
minimum size onward. The number of realizable patterns is
\begin{equation}
 N(n)=\begin{cases}1,&n=1,\\4,&n=2,\\12,&n=3,\\16,&n\geq4.\end{cases}
 \label{eq:junction-sixteen-counts}
\end{equation}
\end{theorem}

\begin{table}[!htbp]\centering\small
\begin{tabular}{@{}lccccr@{}}
\toprule Witness & $\RR$ & $\EE$ & $\mathcal J$ & $\UA$ & Minimum size\\\midrule
$\wmat{0000|-}$ & $\ecode0$ & $\ecode0$ & $\ecode0$ & $\ecode0$ & $3$\\
\midrule
$\wmat{3000|S}$ & $\bcode1$ & $\ecode0$ & $\ecode0$ & $\ecode0$ & $3$\\
$\wmat{0200|-}$ & $\ecode0$ & $\bcode1$ & $\ecode0$ & $\ecode0$ & $3$\\
$\wmat{0030|-}$ & $\ecode0$ & $\ecode0$ & $\bcode1$ & $\ecode0$ & $4$\\
$\wmat{000S|-}$ & $\ecode0$ & $\ecode0$ & $\ecode0$ & $\bcode1$ & $3$\\
\midrule
$\wmat{3200|S}$ & $\bcode1$ & $\bcode1$ & $\ecode0$ & $\ecode0$ & $3$\\
$\wmat{3030|-}$ & $\bcode1$ & $\ecode0$ & $\bcode1$ & $\ecode0$ & $4$\\
$\wmat{100S|-}$ & $\bcode1$ & $\ecode0$ & $\ecode0$ & $\bcode1$ & $3$\\
$\wmat{0230|-}$ & $\ecode0$ & $\bcode1$ & $\bcode1$ & $\ecode0$ & $4$\\
$\wmat{030B|-}$ & $\ecode0$ & $\bcode1$ & $\ecode0$ & $\bcode1$ & $3$\\
$\wmat{003S|S}$ & $\ecode0$ & $\ecode0$ & $\bcode1$ & $\bcode1$ & $2$\\
\midrule
$\wmat{3230|-}$ & $\bcode1$ & $\bcode1$ & $\bcode1$ & $\ecode0$ & $4$\\
$\wmat{130B|-}$ & $\bcode1$ & $\bcode1$ & $\ecode0$ & $\bcode1$ & $3$\\
$\wmat{201S|B}$ & $\bcode1$ & $\ecode0$ & $\bcode1$ & $\bcode1$ & $2$\\
$\wmat{033B|B}$ & $\ecode0$ & $\bcode1$ & $\bcode1$ & $\bcode1$ & $2$\\
\midrule
$\wmat{633B|3}(n)$ & $\bcode1$ & $\bcode1$ & $\bcode1$ & $\bcode1$ & $1$\\
\bottomrule
\end{tabular}
\caption{The sixteen patterns inside $\GG$ in the order
$\RR,\EE,\mathcal J,\UA$. A plain $\bcode1$ indicates membership
and an underlined $\ecode0$ indicates exclusion. Every row occurs
from its listed size onward. The exterior and common witnesses
are given in \cref{eq:junction-four-exterior,eq:junction-common-diagonal}.
For the singleton rows see
\cref{lem:junction-singleton-lower-bounds,lem:junction-singleton-certificates}.
For the pair-only and triple-only rows see
\cref{prop:junction-four-signed-witnesses}. Extensions use real
scalars disjoint from the original spectrum.}
\label{tab:junction-four-witnesses}
\end{table}
\FloatBarrier

\paragraph{Why the two views differ.}
At $n=3$, \cref{prop:UA-position} gives
$\mathcal J\subsetneq\UA$, while $\EE$ remains an independent branch.
The only forbidden four-class patterns are those with membership in
$\mathcal J$ and exclusion from $\UA$; the other twelve occur by
\cref{thm:junction-sixteen}. Panel (a) therefore uses three overlapping
discs for $\RR,\EE,\UA$, with a fourth disc for $\mathcal J$ inside
$\UA$ and crossing both $\RR$ and $\EE$.

For $n\geq4$, a symmetric spatial model uses four solid balls of radius
$a/\sqrt2$ whose centres are the vertices of a regular tetrahedron of
edge length $a$. Each vertex lies in just its own ball; an edge midpoint
lies in exactly its two endpoint balls; a face centroid lies in exactly
its three vertex balls; and the tetrahedron centroid lies in all four.
Together with a point outside all four balls, these give
$4+6+4+1+1=16$ nonempty membership regions. This is a schematic model
of the Boolean classification, not an embedding of matrix space.
Panel (b) looks along the altitude through the $\RR$ vertex, so its
projected centre is the centre of the triangle formed by the other three.
Different depths can project to the same point: along the central ray
one encounters the $\RR$-only region, the fourfold core, and the region
in $\EE,\mathcal J,\UA$ but outside $\RR$. The tetrahedron joins the
centres. The frame for $\GG$ also includes the exterior.
Only panel (a) carries region codes. In panel (b),
\cref{tab:junction-four-witnesses} distinguishes the regions that
overlap in projection.

\subsection{The two junctions at real invertibility and orthogonality}
\label{sec:junction-E-UO}
The arrow $\UO\to\EE$ participates in two comparisons. An
orthogonal coefficient is both real and unitary. Separate coefficients
can satisfy those requirements even when no orthogonal one exists.

\begin{proposition}[Two strict comparisons with one witness]
\label{prop:junction-real-two}
For $n\geq2$,
\[
 \PP\cup\UO\subsetneq\EE,\qquad
 \UO\subsetneq\EE\cap\UA .
\]
Both are equalities in size one. Even $\EE\cap\US$ contains
matrices outside $\PP\cup\UO$ from size two.
\end{proposition}
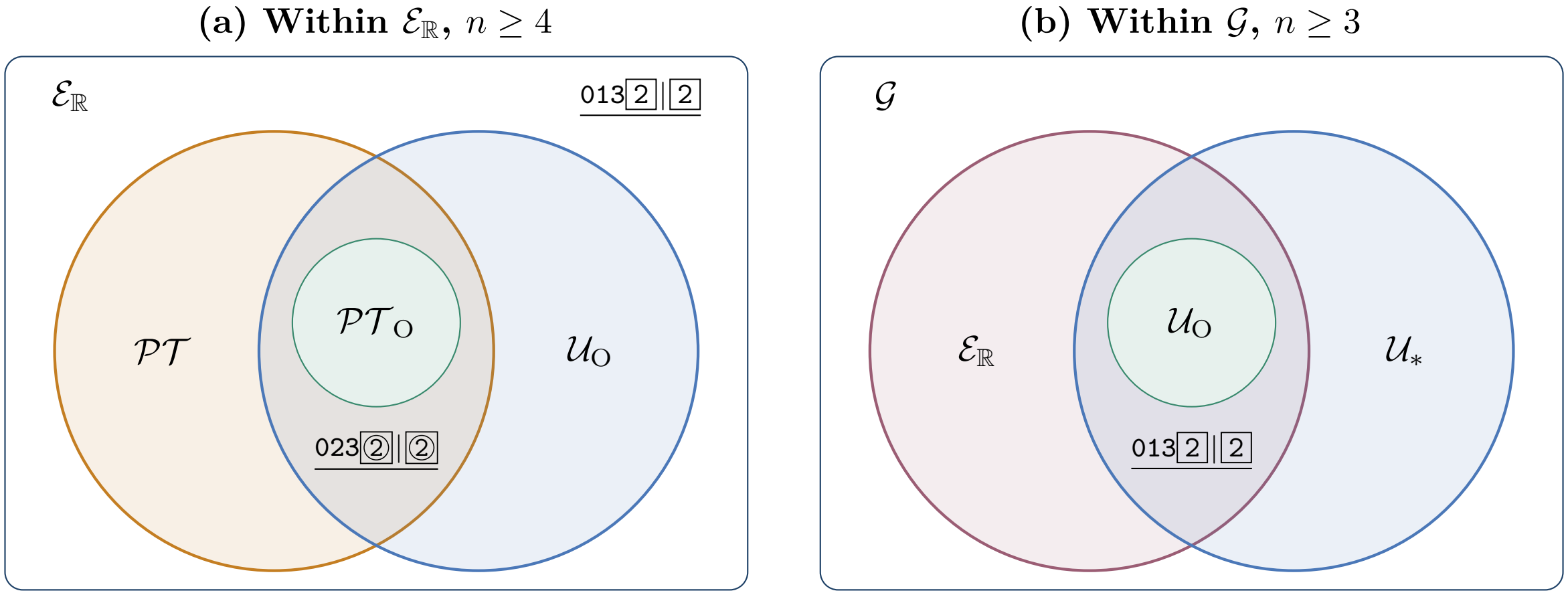
\begin{figure}[!htbp]\centering
\begin{minipage}[t]{.49\linewidth}\centering
\small\textbf{(a) Within \(\EE\), \(n\geq4\)}\par\smallskip
\begin{tikzpicture}[x=1cm,y=1cm,arm/.style={line width=.8pt,fill opacity=.11}]
\draw[rounded corners=5pt,draw=inkblue] (0,0) rectangle (7.34,5.27);
\draw[arm,draw=eulerPT,fill=eulerPT] (2.66,2.36) circle (2.17);
\draw[arm,draw=eulerR,fill=eulerR] (4.68,2.36) circle (2.17);
\draw[draw=eulerJ,fill=eulerJ!12] (3.67,2.64) circle (.83);
\node at (.65,4.88) {$\EE$};
\node at (1.55,2.36) {$\PP$};
\node at (5.79,2.36) {$\UO$};
\node at (3.67,2.64) {$\PTO$};
\node[font=\scriptsize] at (3.67,1.37) {$\wcode{023B|B}$};
\node[font=\scriptsize] at (6.28,4.86) {$\wcode{013S|S}$};
\end{tikzpicture}
\end{minipage}\hfill
\begin{minipage}[t]{.49\linewidth}\centering
\small\textbf{(b) Within \(\GG\), \(n\geq3\)}\par\smallskip
\begin{tikzpicture}[x=1cm,y=1cm,arm/.style={line width=.8pt,fill opacity=.11}]
\draw[rounded corners=5pt,draw=inkblue] (0,0) rectangle (7.34,5.27);
\draw[arm,draw=eulerER,fill=eulerER] (2.66,2.36) circle (2.17);
\draw[arm,draw=eulerR,fill=eulerR] (4.68,2.36) circle (2.17);
\draw[draw=eulerJ,fill=eulerJ!12] (3.67,2.64) circle (.83);
\node at (.65,4.88) {$\GG$};
\node at (1.55,2.36) {$\EE$};
\node at (5.79,2.36) {$\UA$};
\node at (3.67,2.64) {$\UO$};
\node[font=\scriptsize] at (3.67,1.37) {$\wcode{013S|S}$};
\end{tikzpicture}
\end{minipage}
\caption{The same size-two matrix misses both subclasses in (a)
and belongs to both outer classes in (b). At sizes two and three
the lens in (a) is exactly $\PTO$. At size two the right disc
in (b) fills the frame. At size one every indicated set equals
$\R$. The minimum sizes of all cells follow from \cref{tab:eu-full}.}
\label{fig:Euler-junction-real}
\end{figure}
\FloatBarrier
\begin{proof}
The inclusions follow from the definitions. Recall $A_t=X_t+\mathrm iZ$
from \cref{ex:fullcode-At}. With $t=2$ it gives
\[
 \wmat{013S|S}=
 \begin{pmatrix}\mathrm i&2\\-1/2&-\mathrm i\end{pmatrix}.
\]
Its real solutions are $bX_2$. Their squares are $-b^2 I$, and
$X_2^{\mathsf T}X_2=\diag(1/4,4)$, excluding both types of
restricted real witness. Yet $X_2$ is invertible and the matrix
lies in $\US$ by the two-dimensional equality $\GG=\US$.
Disjoint real scalar extensions preserve these properties.
At size one only real scalars are involved.
\end{proof}

\subsection{Do the four immediate superclasses determine Hermiticity?}
\label{sec:four-H-question}
The four arrows leaving $\HH$ in \cref{fig:hierarchy} end at
$\QD,\JS,\US,\VS$. We also compare $\QQ,\JO,\UA$, obtained by
weakening the first three requirements and omitting the transpose
test. A single two-dimensional example separates both intersections
from $\HH$.

\begin{proposition}[The full and projected Hermitian junctions]
\label{prop:hierarchy-H-common-gap}
For every $n\geq2$,
\begin{equation}
 \boxed{\HH\subsetneq\QD\cap\JS\cap\US\cap\VS
                 \subsetneq\QQ\cap\JO\cap\UA.}
 \label{eq:hierarchy-H-common-gap}
\end{equation}
For $n=1$ both intersections and $\HH$ equal $\R$.
In every size, $\HH$ consists exactly of the matrices for which
the $\US$ and $\VS$ equations can use the same symmetric unitary
coefficient.
\end{proposition}
\FloatBarrier
\begin{figure}[!htbp]\centering
\begin{minipage}[t]{.49\linewidth}\centering
\small\textbf{(a) Three tests, \(n\geq4\)}\par\smallskip
\begin{tikzpicture}[x=.87cm,y=.87cm,every node/.style={text=black},
 branch/.style={line width=.8pt,fill opacity=.095}]
\draw[rounded corners=4pt,draw=inkblue] (-4.2,-3.3) rectangle (4.2,4.2);
\draw[branch,draw=eulerR,fill=eulerR] (0,1.69) circle (2.31);
\draw[branch,draw=eulerJO,fill=eulerJO] (1.42,-.75) circle (2.31);
\draw[branch,draw=inkblue,fill=inkblue] (-1.42,-.75) circle (2.31);
\draw[draw=eulerH,fill=eulerH,fill opacity=.16] (0,-.12) circle (.46);
\node at (0,2.94) {$\QQ$};
\node at (2.52,-1.12) {$\JO$};
\node at (-2.52,-1.12) {$\UA$};
\node at (0,-.12) {$\HH$};
\node at (-3.8,3.8) {$\GG$};
\fill[inkblue] (0,.68) circle (.06);
\node[font=\scriptsize] at (2.87,2.91) {$\wcode{433B|B}\,[2]$};
\draw[->,inkblue] (2.38,2.65)--(.08,.74);
\end{tikzpicture}
\end{minipage}\hfill
\begin{minipage}[t]{.49\linewidth}\centering
\small\textbf{(b) Four tests, \(n\geq8\)}\par\smallskip
\begin{tikzpicture}[x=.87cm,y=.87cm,every node/.style={text=black},
 branch/.style={line width=.8pt,fill opacity=.09}]
\draw[rounded corners=4pt,draw=inkblue] (-4.2,-3.3) rectangle (4.2,4.2);
\draw[branch,draw=eulerJO,fill=eulerJO] (0,1.632993) circle (2);
\draw[branch,draw=inkblue,fill=inkblue] (-1.414214,-.816497) circle (2);
\draw[branch,draw=eulerJ,fill=eulerJ] (1.414214,-.816497) circle (2);
\draw[branch,draw=eulerR,fill=eulerR] (0,0) circle (2);
\EulerTag[\small]{\QD}{0,1.24}{0,2}
\node[font=\small] at (0,2.82) {$\JS$};
\node[font=\small] at (-2.48,-1.44) {$\US$};
\node[font=\small] at (2.48,-1.44) {$\VS$};
\node at (-3.8,3.8) {$\GG$};
\end{tikzpicture}
\end{minipage}
\caption{The Hermitian junction inside $\GG$. Panel (a) shows the
three coarser tests in \eqref{eq:hierarchy-H-common-gap}. The marked
matrix also satisfies all four tests in (b). Panel (b) uses the
tetrahedral top view of \cref{fig:Euler-junction-union}, with $\QD$
at the apex. The $\VS$ ball denotes $\GG\cap\VS$. All sixteen
spatial patterns occur from size eight. The common region contains
$\HH$ strictly. See \cref{tab:H-neighbour-patterns} for smaller sizes.}
\label{fig:Euler-junction-H-common}
\end{figure}
\FloatBarrier

\begin{proof}
For $A=L\Lambda L^\dagger$ with $L$ unitary and $\Lambda$ real
diagonal, $I$ supplies both the diagonal metric and the symmetric
orthogonal adjoint witness. The symmetric unitary $W=LL^{\mathsf T}$
satisfies $AW=WA^*=WA^{\mathsf T}$. Conversely these last two
equations with one invertible $W$ imply $A^*=A^{\mathsf T}$, hence
$A=A^\dagger$. The second inclusion follows by nesting.

For strictness take
\begin{equation}
 \wmat{433B|B}=\begin{pmatrix}0&1\\4&0\end{pmatrix},\qquad
 O=\begin{pmatrix}0&1\\1&0\end{pmatrix}.
 \label{eq:junction-nonhermitian-witness}
\end{equation}
Its two distinct eigenvalues are $\pm2$, so $\wmat{433B|B}\in\QQ$.
Equivalently, the positive metric $\eta=\diag(4,1)$ satisfies
$(\wmat{433B|B})^\dagger\eta=\eta \wmat{433B|B}$.
The exchange also satisfies $\wmat{433B|B}O=O(\wmat{433B|B})^\dagger$.
Since $O$ is symmetric orthogonal, it gives $\JS$. The same
$O$ gives $\VS$ because the matrix is real. The identity gives
$\US$, but the two unequal off-diagonal entries exclude $\HH$.
Extending the metric and each coefficient by the identity proves
strictness at all larger sizes. For the second strict inclusion,
$\wmat{333B|B}=\left(\begin{smallmatrix}1&1\\0&2\end{smallmatrix}\right)$
from the \hyperref[ex:aux-triangular]{triangular example} belongs to the
projected intersection. Its one-sided off-diagonal support excludes
$\QD$ in every disjoint extension. The scalar case is immediate.
\end{proof}

Thus even imposing any subfamily of the four separate tests cannot
recover $\HH$ for $n\geq2$. Requiring one common coefficient for the
two symmetric-unitary tests does recover it. Requiring the same
coefficient also in the adjoint equation gives precisely $\RSym$,
since then $A^*=A^{\mathsf T}=A^\dagger$ and the converse uses $I$.
The three-test regions in \cref{fig:Euler-junction-H-common}(a)
are developed in
\cref{sec:RJ-antiunitary-refinement,sec:RU-adjoint-exclusion,sec:JU-nonreal-witness}.

\Needspace{16\baselineskip}
\paragraph{The sixteen patterns at the Hermitian junction.}
Panel (b) of \cref{fig:Euler-junction-H-common} shows the four
immediate superclasses of $\HH$ within $\GG$. Here the indicators
refer, in order, to $\QD,\JS,\US,\VS$. A $1$ records membership
and a $0$ records exclusion. The witness column retains the full
five-coordinate code. Since $\VS$ extends outside $\GG$, we
give the minimum size of each pattern in both $M_n(\C)$ and $\GG$.

The proof in \cref{sec:H-neighbour-patterns} uses the real-spectrum
threshold and a commutant lemma from the branch comparisons.

\begin{theorem}[All four tests at the Hermitian junction]
\label{thm:H-neighbour-patterns}
The numbers of realizable patterns in $M_n(\C)$ and in $\GG$ are
\begin{equation}
 \begin{array}{c|rrrrr}
 n &1&2&3&4\text{--}7&\geq8\\\hline
 M_n(\C)&2&5&10&13&16\\
 \GG&1&4&10&13&16
 \end{array}
 \label{eq:H-neighbour-count}
\end{equation}
The all-positive pattern contains $\HH$ in every dimension.
Separating out $\HH$ adds one more region from size two in both
ambient sets.
\end{theorem}
\begin{table}[!htbp]\centering\small
\caption{All patterns for the immediate superclasses of $\HH$.
The two size columns are the sharp minima in the ambient sets shown.
All codes are for witnesses in $\GG$. The scalar $[\mathrm i]$
attains the smaller exterior minimum in the second row.}
\label{tab:H-neighbour-patterns}
\renewcommand{\arraystretch}{1.17}\setlength{\tabcolsep}{5pt}
\begin{tabular*}{\linewidth}{@{\extracolsep{\fill}}ccccrrcl@{}}
\toprule
$\QD$ & $\JS$ & $\US$ & $\VS$ & $M_n(\C)$ & $\GG$ & Witness & Construction\\\midrule
0&0&0&0 & 3&3 & $\wcode{0000|-}$ & \eqref{eq:junction-four-exterior}\\
0&0&0&1 & 1&3 & $\wcode{3200|S}$ & \eqref{eq:UA-PT-separation-three}\\
0&0&1&0 & 3&3 & $\wcode{130B|-}$ & \cref{ex:short-orbit-words}\\
0&0&1&1 & 2&2 & $\wcode{031B|S}$ & \hyperref[ex:aux-G6]{$G(6)$}\\
0&1&0&0 & 4&4 & $\wcode{0030|-}$ & \eqref{eq:junction-singleton-J}\\
0&1&0&1 & 4&4 & $\wcode{013O|B}$ & \eqref{eq:UA-minus-without-plus}\\
0&1&1&0 & 8&8 & $\wcode{033B|O}$ & \eqref{eq:H-neighbour-phases}\\
0&1&1&1 & 2&2 & $\wcode{033B|B}$ & $J_0$\\\midrule
1&0&0&0 & 3&3 & $\wcode{4000|-}$ & \eqref{eq:hierarchy-diagonal-triangle}\\
1&0&0&1 & 3&3 & $\wcode{4200|B}$ & \eqref{eq:H-neighbour-three}\\
1&0&1&0 & 3&3 & $\wcode{430B|-}$ & \eqref{eq:H-neighbour-three}\\
1&0&1&1 & 2&2 & $\wcode{431B|S}$ & \cref{cor:diamond-V-positive}\\
1&1&0&0 & 4&4 & $\wcode{4230|-}$ & \eqref{eq:H-neighbour-four}\\
1&1&0&1 & 8&8 & $\wcode{423O|B}$ & \eqref{eq:H-neighbour-eight}\\
1&1&1&0 & 8&8 & $\wcode{433B|O}$ & \eqref{eq:H-neighbour-phases}\\
1&1&1&1 & 1&1 & $\wcode{633B|3}$ & $[1]$\\
\bottomrule
\end{tabular*}
\end{table}
\FloatBarrier

The two ambient counts differ only for the pattern $(0,0,0,1)$
at sizes one and two. Within $\GG$ it first occurs at three.
The three rows with minimum size eight complete the sixteen
regions shown in panel (b).

\subsection{Does the full three-way overlap give orthogonal parity?}
\label{sec:junction-PTO-full}
\begin{proposition}[Separate parities and antiunitary coefficients]
\label{prop:hierarchy-PT-US-gap}
Put $\mathcal I_{\PP,\mathrm U}=\PP\cap\US\cap\UO$. Then
\begin{equation}
 \begin{array}{rll}
 n\leq3&\PTO=\mathcal I_{\PP,\mathrm U}=\PP\cap\UO,\\
 n\geq4&\PTO\subsetneq\mathcal I_{\PP,\mathrm U}\subsetneq\PP\cap\UO .
 \end{array}
 \label{eq:junction-three-PT}
\end{equation}
The comparison obtained on dropping the orthogonal arm is
\begin{equation}
 \PTO\subseteq\mathcal I_{\PP,\mathrm U}\subseteq\PP\cap\US,\qquad
 \mathcal I_{\PP,\mathrm U}=\PP\cap\US\ \Longleftrightarrow\ n=1 .
 \label{eq:junction-PT-US-overlap}
\end{equation}
Dropping the parity test instead gives
$\mathcal I_{\PP,\mathrm U}\subsetneq\US\cap\UO$ for every $n\geq2$.
\end{proposition}
\FloatBarrier
\begin{figure}[!htbp]\centering
\begin{minipage}[t]{.49\linewidth}\centering
\small\textbf{(a) Two tests, \(n\geq3\)}\par\smallskip
\begin{tikzpicture}[x=1cm,y=1cm,arm/.style={line width=.8pt,fill opacity=.11}]
\draw[rounded corners=5pt,draw=inkblue] (0,0) rectangle (7.34,6.52);
\draw[arm,draw=eulerPT,fill=eulerPT] (2.66,3) circle (2.17);
\draw[arm,draw=eulerR,fill=eulerR] (4.68,3) circle (2.17);
\draw[draw=eulerJ,fill=eulerJ!12] (3.67,3.28) circle (.83);
\node at (.65,6.13) {$\GG$};
\node at (1.55,3) {$\PP$};
\node at (5.79,3) {$\US$};
\node at (3.67,3.28) {$\PTO$};
\fill[inkblue] (3.67,1.83) circle (.055);
\node[font=\scriptsize,above=2pt] at (3.67,1.83) {$\wcode{321S|S}\,[2]$};
\end{tikzpicture}
\end{minipage}\hfill
\begin{minipage}[t]{.49\linewidth}\centering
\small\textbf{(b) Three tests, \(n\geq4\)}\par\smallskip
\begin{tikzpicture}[x=1cm,y=1cm,arm/.style={line width=.8pt,fill opacity=.11}]
\draw[rounded corners=5pt,draw=inkblue] (0,0) rectangle (7.34,6.52);
\draw[arm,draw=eulerPT,fill=eulerPT] (2.46,2.35) circle (2.13);
\draw[arm,draw=eulerR,fill=eulerR] (4.88,2.35) circle (2.13);
\draw[arm,draw=eulerJO,fill=eulerJO] (3.67,4.21) circle (2.13);
\draw[draw=eulerJ,fill=eulerJ!14] (3.67,2.94) circle (.55);
\node at (.65,6.13) {$\GG$};
\node at (1.47,1.92) {$\PP$};
\node at (5.87,1.92) {$\US$};
\node at (3.67,5.35) {$\UO$};
\node[font=\small] at (3.67,2.94) {$\PTO$};
\node[font=\scriptsize] at (6.22,5.89) {$\wcode{023B|B}$};
\draw[->,inkblue] (5.78,5.66)--(3.67,3.81);
\end{tikzpicture}
\end{minipage}
\caption{Adding the $\UO$ test changes the first strict gap from two
to four. The marked point in (a) lies outside $\UO$. The arrow in (b)
ends inside all three discs and outside $\PTO$. At size three
$\UO\subseteq\US$ and $\PP\cap\UO=\PTO$. At size two $\US=\GG$
as well. See \cref{tab:eu-full} for the individual regions.}
\label{fig:Euler-junction-PT-US}
\end{figure}
\FloatBarrier

\begin{proof}
\emph{Lower bound for the three-way gap.}
Orthogonal parity implies all three tests. Conversely suppose
$A\in\PP\cap\UO$ and $n\leq3$. Normalize the orthogonal
coefficient by \eqref{eq:JO-normalized-count-types}. Only a
two-dimensional skew block can obstruct an involution.
For $A_-=X+\mathrm iY$ on this block, the equations
$XJ_0=J_0X$ and $YJ_0=-J_0Y$ give
\[
 X=aI+bJ_0,\qquad Y=cZ+dF,\qquad a,b,c,d\in\R .
\]
If $Y=0$, take $I$. If $b=0$, diagonalize the real symmetric
traceless $Y$ orthogonally and exchange its two eigendirections.
These choices combine with the involution on the remaining block.
Otherwise $X$ has eigenvalues $a\pm\mathrm i b$, disjoint from
the real part of the possible scalar summand. A real parity commutes
with the full entrywise real part and must therefore restrict to
this block. Here it has form $rI+sJ_0$, and anticommutation with
$Y\ne0$ forces $r=0$. Its square cannot be $I$. This contradiction
gives $\PP\cap\UO=\PTO$ through size three.

\emph{Omitting one test.}
The matrix $\wmat{013B|B}$ in \cref{sec:diamond-U} lies in
$\US\cap\UO$ outside $\PP$. In the other direction, the oblique
parity of $\wmat{321S|S}$ in \eqref{eq:UA-oblique-two} certifies
$\PP$. The symmetric unitary $U_2=\diag(\mathrm i,1)$ implements
conjugation. All real solutions are multiples of that oblique
parity by \cref{prop:real-antiunitary}, so none is orthogonal.
This proves both strict comparisons starting at two. At one all
sets in the proposition consist of real scalars.

\emph{Two distinct failures at four.}
Use $J_0,F,Z$ from \cref{sec:diamond-intersections} and set
\begin{equation}
 \begin{gathered}
 T=\begin{pmatrix}0&2\\-1/2&0\end{pmatrix},\qquad B=I_2\otimes T,
 \qquad \mathcal P=J_0\otimes T,\qquad O=J_0\otimes I_2,\\
 A_0=\wmat{023B|B}=B+(J_0+\mathrm iZ)\otimes I_2,\\
 A_-=\wmat{023O|B}=B+J_0\otimes I_2+\mathrm iZ\otimes T .
 \end{gathered}
 \label{eq:eu-pair}
\end{equation}
For each $A$ direct multiplication gives
\[
 \begin{gathered}
 A\mathcal P=\mathcal PA^*,\qquad \mathcal P^2=I,\qquad AO=OA^*,\\
 A(F\otimes F)=(F\otimes F)A^\dagger,\qquad
 A(Z\otimes F)=(Z\otimes F)A^{\mathsf T}.
 \end{gathered}
\]
Thus both admit an oblique parity and an orthogonal coefficient.
The adjoint and transpose coefficients are real symmetric
involutions. Neither matrix is symmetric, and the characteristic
polynomials are $x^4+6x^2+1$ and $(x^2+1)^2$, respectively.
Indeed, on each eigenspace of $B$ for $t=\pm\mathrm i$, the
remaining summand is traceless with square $-2I$ for $A_0$ and
zero for $A_-$.

In both examples $B$ is a real polynomial in the matrix,
\[
 B=-(A_0^3+5A_0)/2=(A_-^3+3A_-)/2 .
\]
These identities follow by cubing the commuting sums above.
Any real orthogonal conjugation coefficient commutes with $B$
and therefore with $B^{\mathsf T}$. Since $TT^{\mathsf T}$ has
distinct diagonal entries and $T$ exchanges the axes, the common
commutant consists of $R\otimes I_2$. The real and imaginary
parts now force $RJ_0=J_0R$ and $RZ=-ZR$. Orthogonality leaves
only $R=\pm J_0$. Neither choice squares to $I$.

For $A_0$ a symmetric unitary coefficient is
$((F+\mathrm iI_2)/\sqrt2)\otimes I_2$, so
$A_0\in\mathcal I_{\PP,\mathrm U}\setminus\PTO$. For $A_-$, any commuting
unitary also commutes with $B,B^{\mathsf T}$, so it is
$R\otimes I_2$. Now $I_2,T$ are linearly independent, giving
$[R,J_0]=[R,Z]=0$. Hence $R$ is scalar. Every unitary
conjugation coefficient is a phase multiple of $O$ and is skew.
Thus $A_-\in(\PP\cap\UO)\setminus\US$. All exclusions persist
under disjoint real scalar extension.
\end{proof}

The first matrix in \eqref{eq:eu-pair} separates three independent
requirements from one common witness. A real involution, a symmetric
unitary and a real orthogonal coefficient all exist. None can be
chosen to have all three properties.

\FloatBarrier

\subsection{Do the Hermitian and orthogonal-parity PT-symmetric classes cover \texorpdfstring{$\US$}{U\_S}?}
\begin{proposition}[Strict containment of $\HH\cup\PTO$ in $\US$ for $n\geq2$]
\label{prop:hierarchy-UA-union-gap}
The exact relation is
\begin{equation}
 \HH\cup\PTO
 \begin{cases}
 =\US,&n=1,\\
 \subsetneq\US,&n\geq2.
 \end{cases}
 \label{eq:junction-UA-incoming}
\end{equation}
\end{proposition}
\FloatBarrier
\begin{figure}[!htbp]
\centering
\begin{tikzpicture}[x=1cm,y=1cm,every node/.style={text=black}]
\useasboundingbox (0,0) rectangle (14.8,5.8);
\draw[rounded corners=3pt,draw=inkblue] (0,0) rectangle (14.8,5.8);
\node[anchor=north east,font=\Large] at (14.5,5.6) {$\US$};
\draw[line width=.8pt,draw=eulerH,fill=eulerH,fill opacity=.085]
 (5.55,2.65) circle (2.55);
\draw[line width=.8pt,draw=eulerPTO,fill=eulerPTO,fill opacity=.085]
 (8.75,2.65) circle (2.55);
\draw[line width=.8pt,draw=eulerSR,fill=eulerSR,fill opacity=.16]
 (7.15,2.85) circle (.65);
\node[font=\Large] at (4.25,2.65) {$\HH$};
\node[font=\Large] at (10.05,2.65) {$\PTO$};
\node[font=\large] at (7.15,2.85) {$\RSym$};
\fill[inkblue] (7.15,1.35) circle (.055);
\node[fill=white,fill opacity=.90,text opacity=1,inner sep=.8pt,above=4pt,font=\scriptsize] at (7.15,1.35) {$\wcode{533B|B}\, [2]$};
\fill[inkblue] (13.2,1.1) circle (.055);
\node[fill=white,fill opacity=.90,text opacity=1,inner sep=.8pt,above=4pt,font=\scriptsize] at (13.2,1.1) {$\wcode{321S|S}\, [2]$};
\end{tikzpicture}
\caption{Shared Euler view of the two junctions at $\US$ and $\RSym$,
shown for $n\geq3$. The point $\wcode{321S|S}\oplus D$ lies in $\US$ outside
$\HH\cup\PTO$, so the union does not exhaust $\US$.
Inside the overlap, $\wcode{533B|B}\oplus D$ lies in
$\HH\cap\PTO$ outside $\RSym$, so this intersection does not
reduce to real symmetry. Nevertheless $\RSym=\CSym\cap\HH$ exactly.
Here $D$ consists of disjoint real scalar blocks and is absent at size two.
For $n=2$ the outer contours become nested, since
$\HH\subsetneq\PTO$ and $\HH\cap\PTO=\HH$; both strict gaps
remain. At $n=1$ the union fills $\US$ and the overlap equals $\RSym$.}
\label{fig:Euler-junction-UA-union}
\label{fig:Euler-junction-real-symmetric}
\end{figure}
\FloatBarrier

\begin{proof}
The containments follow from \cref{prop:UA-position}. The preceding
junction proves $\wmat{321S|S}\in\US\setminus\PTO$ using
$U_2=\diag(\mathrm i,1)$. The same matrix is not Hermitian, so
$\wmat{321S|S}\in\US\setminus(\HH\cup\PTO)$.
Disjoint real scalar extensions preserve both exclusions.
At $n=1$ the classes coincide with the real scalars.
\end{proof}

The second marked region in \cref{fig:Euler-junction-real-symmetric}
is the Hermitian PT overlap at the real-symmetric endpoint. Its
transpose counterpart below shows why adding $\CSym$ changes the
answer.
\FloatBarrier

\subsection{Do Hermitian and complex-symmetric matrices cover \texorpdfstring{$\VS$}{V\_S}?}
\label{sec:VS-union}
\begin{proposition}[The two subclasses of the symmetric transpose arm]
\label{prop:junction-VS}
For $n=1$, $\HH\cup\CSym=\VS=\C$. For every $n\geq2$,
\[
 \HH\cup\CSym\subsetneq\VS .
\]
The difference already meets $\QD\cap\PTO$.
\end{proposition}
\begin{figure}[!htbp]\centering
\begin{minipage}[t]{.49\linewidth}\centering
\small\textbf{(a) Union in \(\VS\), \(n\geq2\)}\par\smallskip
\begin{tikzpicture}[x=1cm,y=1cm,arm/.style={line width=.8pt,fill opacity=.11}]
\draw[rounded corners=5pt,draw=inkblue] (0,0) rectangle (7.34,6.15);
\draw[arm,draw=eulerR,fill=eulerR] (2.62,2.93) circle (2.21);
\draw[arm,draw=eulerJO,fill=eulerJO] (4.72,2.93) circle (2.21);
\node at (.65,5.76) {$\VS$};
\node at (1.62,2.93) {$\HH$};
\node at (5.72,2.93) {$\CSym$};
\node at (3.67,2.93) {$\RSym$};
\node[font=\scriptsize] at (6.24,5.69) {$\wcode{233B|B}$};
\end{tikzpicture}
\end{minipage}\hfill
\begin{minipage}[t]{.49\linewidth}\centering
\small\textbf{(b) Intersection in \(M_n(\C)\), \(n\geq3\)}\par\smallskip
\begin{tikzpicture}[x=1cm,y=1cm,arm/.style={line width=.8pt,fill opacity=.11}]
\draw[rounded corners=5pt,draw=inkblue] (0,0) rectangle (7.34,6.15);
\draw[arm,draw=eulerR,fill=eulerR] (2.42,3.52) circle (2);
\draw[arm,draw=eulerJO,fill=eulerJO] (4.92,3.52) circle (2);
\draw[arm,draw=eulerPT,fill=eulerPT] (3.67,2.71) circle (2.56);
\node at (1.45,4.59) {$\HH$};
\node at (5.89,4.59) {$\CSym$};
\node at (3.67,.88) {$\PTO$};
\node at (3.67,3.52) {$\RSym$};
\node[font=\scriptsize] at (2.04,2.76) {$\wcode{533B|B}$};
\node[font=\scriptsize] at (5.30,2.76) {$\wcode{033B|3}$};
\end{tikzpicture}
\end{minipage}
\caption{Two roles of complex symmetry. The entire lens in (a)
is real symmetric. In (b) the lens lies inside $\PTO$, although
each of the other two pairwise overlaps extends beyond $\RSym$.
The two codes in (b) are size-two witnesses. For $n=2$ the
Hermitian disc lies entirely inside $\PTO$. The proof below
accounts for all seven possible cells.}
\label{fig:Euler-junction-transpose}
\end{figure}
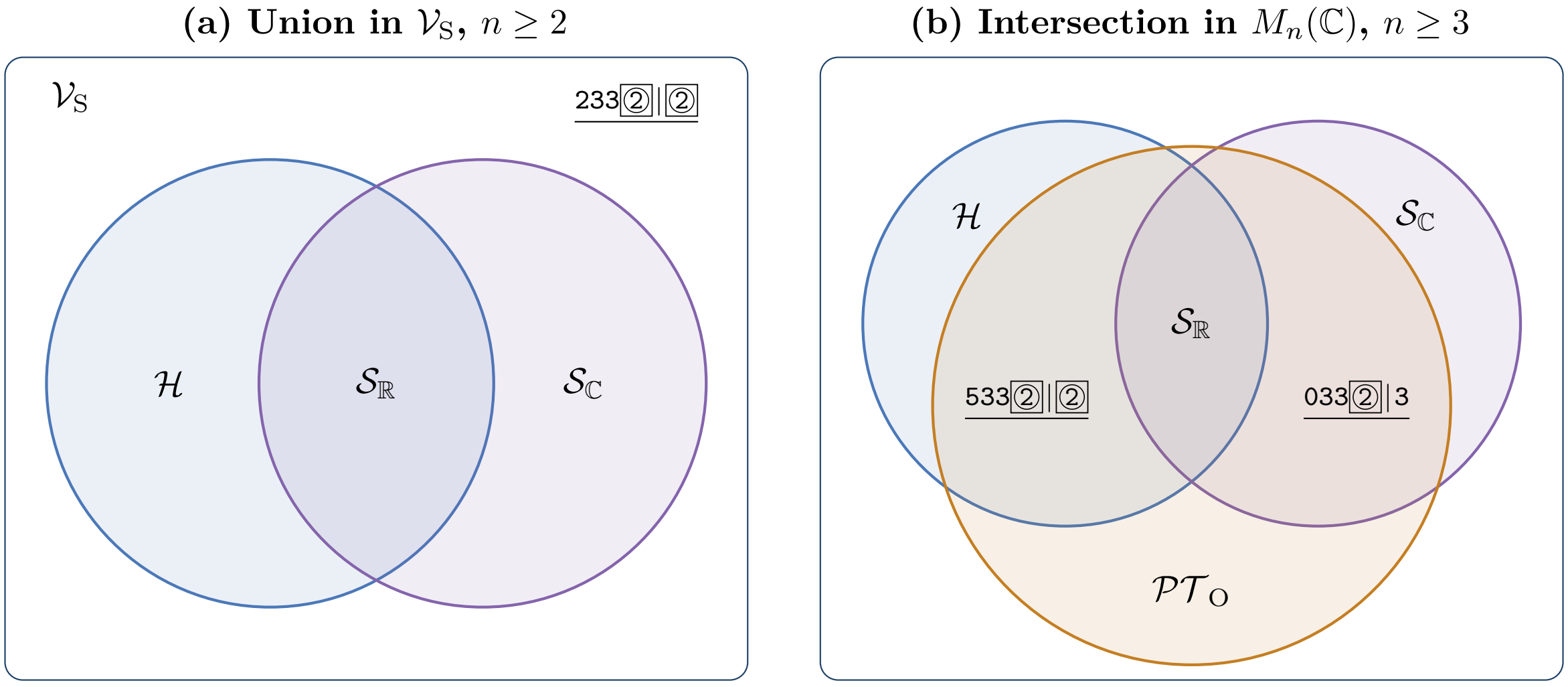
\FloatBarrier
\begin{proof}
The two containments follow from the witnesses $LL^{\mathsf T}$
for a Hermitian matrix and $I$ for a complex-symmetric matrix.
At size one complex symmetry is automatic. At two,
$\wmat{233B|B}=N_2$ admits the exchange $F$ but belongs to
neither subclass. The example $\wmat{433B|B}$ in
\eqref{eq:junction-nonhermitian-witness} additionally has a positive
diagonal metric and parity $I$. Both examples extend by disjoint
real scalars. In (a) the other cells contain $[1]$,
$\wmat{533B|B}$ and $[\mathrm i]$, with extensions as necessary.
\end{proof}

\subsection{Which tests recover real symmetry?}
\begin{proposition}[The three superclasses of real symmetry]
\label{prop:hierarchy-real-symmetric-gap}
For every size,
\begin{equation}
 \begin{aligned}
 \RSym&=\HH\cap\CSym\cap\PTO=\HH\cap\CSym\\
 &=\{A\in\HH:A=A^*\}=\{A\in\HH:AK=KA\}.
 \end{aligned}
 \label{eq:junction-real-symmetric-identity}
\end{equation}
For $n\geq2$ the other two pairs satisfy
\begin{equation}
 \RSym\subsetneq\HH\cap\PTO,\qquad
 \RSym\subsetneq\CSym\cap\PTO.
 \label{eq:hierarchy-real-symmetric-gap}
\end{equation}
Both pairs give $\RSym$ at size one.
\end{proposition}
\begin{proof}
The equations $A^{\mathsf T}=A$ and $A^\dagger=A$ give $A^*=A$,
equivalently $AK=KA$. Conversely a real Hermitian matrix is
symmetric and admits $\mathcal P=I$. This proves the identity
and explains why the parity test is redundant in the triple.
For the first strict pair take
\begin{equation}
 \wmat{533B|B}=\begin{pmatrix}1&\mathrm i\\-\mathrm i&2\end{pmatrix},
 \qquad \mathcal P=\diag(1,-1).
 \label{eq:junction-nonreal-Hermitian-witness}
\end{equation}
Direct multiplication gives
\begin{equation}
 (\wmat{533B|B})^\dagger=\wmat{533B|B},\qquad
 \wmat{533B|B}\mathcal P=\mathcal P (\wmat{533B|B})^*,\qquad
 \mathcal P^2=\mathcal P^{\mathsf T}\mathcal P=I.
\end{equation}
Thus $\wmat{533B|B}\in\HH\cap\PTO$, but its nonzero imaginary
entries exclude $\RSym$. It even has a simple real spectrum,
$\{(3-\sqrt5)/2,(3+\sqrt5)/2\}$ and hence unbroken PT symmetry.
Disjoint real scalar extensions preserve this example.

For the second pair take $\wmat{033B|3}=\mathrm iF$.
It is complex symmetric, and $Z$ is both an orthogonal parity
and an adjoint involution. Its eigenvalues $\pm\mathrm i$ exclude
Hermiticity. Both pairwise gaps thus start at two.

For completeness, read \cref{fig:Euler-junction-transpose}(b) in
the order $\HH,\CSym,\PTO$. At one, the triple and the
complex-symmetric-only region contain $[1]$ and $[\mathrm i]$.
At two, the two pairwise gaps above occur together with the
$\PTO$-only region ($N_2$) and the exterior ($\wmat{003S|S}$).
The Hermitian-only cell first appears at three by
\cref{thm:hierarchy-complete} and $\wmat{503S|S}$ in
\eqref{eq:intersections-H-triangle}. The identity
\eqref{eq:junction-real-symmetric-identity} forbids the remaining
cell. This gives $2,6,7$ regions at sizes $1,2,\geq3$, respectively.
All seven can even be realized in $\VS$.
\end{proof}

\paragraph{From the junctions to the branch comparisons.}
Only $\RSym$ is recovered by its full intersection in every
dimension. The four tests at $\HH$ admit a common non-Hermitian
matrix from size two, while the three at $\PTO$ first admit a
counterexample at four. This distinction disappears if the
orthogonal arm is omitted. \Cref{tab:junction-map} records all
eleven conclusions.

We next determine the positions of one matrix on two branches
at a time. For instance, the symmetric-arm gaps of $\UA$ and $\VT$
start at four and eight, respectively. Simultaneous failure of
both symmetric tests within $\UA\cap\VT$ first occurs at ten by
\cref{thm:gi-uv-full}. After the ten pairwise comparisons and the
exterior cases we return to the proofs of
\cref{thm:junction-sixteen,thm:H-neighbour-patterns}.
\FloatBarrier

\section{General intersection criteria}
\label{sec:general-intersections}
\label{sec:all-intersections}
There are two ways to read a branch comparison. A positive
intersection asks which tests a matrix must pass. An exact
position also records where it stops on each branch.
For instance, $\QQ\cap\UA$ contains every Hermitian matrix.
The exact pair $(s,u)=(3,1)$ requires membership in $\QQ\cap\UA$
and exclusion from $\QD$ and both antiunitary arms.
Its first size is eight.

\paragraph{Five coordinates and ten comparisons.}
\label{sec:gi-five-branches}
We use the same five coordinates throughout this section. Each
line below runs from larger to smaller classes. On either diamond,
the middle level requires membership in at least one arm.
\begin{equation}
\begin{aligned}
 s:&\quad \GG\supseteq\RR\supseteq\Nzero\supseteq\QQ
              \supseteq\QD\supseteq\HH\supseteq\RSym,\\
 e:&\quad \EE\supseteq\PP\supseteq\PTO,\\
 j:&\quad \mathcal J\supseteq\JO\supseteq\JS\supseteq\HH,\\
 u:&\quad \UA\supseteq(\US\cup\UO)\supseteq\PTO,\\
 v:&\quad \VT\supseteq(\VS\cup\VO)\supseteq\CSym.
\end{aligned}
\label{eq:gi-five-branches}
\end{equation}
The last line extends outside $\GG$. Each of the other four
lists lies inside $\GG$. The two unions are convenient levels
within the twenty-one-class hierarchy. They introduce no new
class labels. In particular,
\[
 \cset{0002|2}=\bigcup_{X\in\{\US,\UO\}}
                    \ \bigcup_{Y\in\{\VS,\VO\}}(X\cap Y).
\]
A double frame requires both arms and allows different witnesses.
The bottom of the antiunitary diamond is $\PTO$, recorded by $e=3$.
The bottom of the transpose diamond is $\CSym$, recorded by $v=3$.
The two arm tests alone do not force the corresponding bottom class.

\paragraph{Reading the tables.}
The ten choices of two slots in $(s,e,j,u\mid v)$ give ten
comparisons inside $\GG$. Each table of exact positions specifies
a minimum dimension $d$ and a witness there, or excludes the
cell in all sizes. To recover an inclusive intersection, select
the admissible rows and columns and retain the cells with $d\leq n$.
Their union is exactly the required set. The other slots are left
unspecified, subject to the simultaneous membership constraints.
For example, $\QD\cap(\VS\cup\VO)$ uses $s\geq4$ and the
three framed columns together with $v=3$ in \cref{tab:gi-rv-full}.
The exact value $v=\varnothing$ means failure of $\VT$.
To select $\PTO$ inside a double frame on $u$, impose $e=3$.
For $\HH$ at the foot of the adjoint chain, impose $s\geq5$.
These shared endpoints have their own tests even when the displayed
pair of slots leaves $e$ or $s$ free.

After the endpoint identities in \cref{sec:shared-endpoint-pairs},
we take each coordinate of \eqref{eq:gi-five-branches} in turn and
compare it with every coordinate to its right in $(s,e,j,u\mid v)$.
The four groups of comparisons are
\[
 \underbrace{(s,e),\ (s,j),\ (s,u),\ (s,v)}_{\text{main sequence}}
 \qquad\underbrace{(e,j),\ (e,u),\ (e,v)}_{\text{real conjugation}}
 \qquad\underbrace{(j,u),\ (j,v)}_{\text{adjoint}}
 \qquad\underbrace{(u,v)}_{\text{antiunitary}} .
\]
\Cref{tab:gi-coverage} indexes the ten exact tables in this order.
\Cref{tab:gi-grouped} gives the counts when each pair of diamond
arms is combined into its union. Realizing several pairs with
one matrix requires a further argument.

Some entries use matrices whose calculations are grouped with
the junction proofs. For example, the $(s,u)$ comparison uses
the size-eight matrix in \eqref{eq:H-neighbour-eight}. In each
such case the entry uses only the direct calculation for that matrix.
The pairwise bounds are thus available independently of the
sixteen-pattern counts.

The membership tests build on known equivalence criteria.
For $A=X+\mathrm iY$, membership in $\EE$ is simultaneous real
similarity of $(X,Y)$ and $(X,-Y)$.
The rank-pencil separation theorem of
\cite[Theorem~1.1]{DerksenKlepMakamVolcic}
therefore applies directly. The matched-adjoint/transpose reductions
used below are instances of \cite[Proposition~4.1]{DerksenKlepMakamVolcic}.
Here the enumeration also requires deciding which equivalences
can hold or fail simultaneously in each dimension.

\paragraph{Inclusive grids and Euler diagrams.}
A grid entry is the intersection of the row and column classes.
For instance, $\loc{1100|.}$ selects $\RR\cap\EE$ and
$\loc{5300|.}$ selects $\HH\cap\PTO$. The grids follow
\eqref{eq:gi-five-branches}. For a diamond, the first three columns
(or rows) give the parent, the union and the bottom. The last two
give the individual arms. A stronger requirement can only shrink the
intersection. The two arms need not be comparable.

Each Euler diagram retains the tests specified immediately before
it. In comparisons with a diamond, the symmetric and orthogonal
arms appear together. Solid lines mark the symmetric arm and dashed
lines the orthogonal arm. Panel headings identify coincident tests,
and the accompanying text identifies any excluded discs. The frame is
$\GG$ unless stated otherwise. At size one every test holds in
$\GG$, so the panels start at size two.
Plain codes denote inclusive intersections throughout.
Areas and the number of pieces drawn carry no information about
dimension or connectedness.

\paragraph{Membership in a grid cell.}
Test the row and column conditions on the same matrix. Each
condition permits its own witness unless a common witness is
explicitly required. No commutation between witnesses is assumed.
The predicates in \eqref{eq:eight-predicates} below and the
criteria of \cref{sec:membership-algorithms} give the following rules.
\begin{itemize}
\item For $s$, use $\mathsf L$ for $\RR$, add $Aq_A(A)=0$ for
$\Nzero$, and use $\mathsf L\land\mathsf D$ for $\QQ$.
For $\QD$ apply \cref{thm:QD-cycles}. The endpoint tests for
$\HH$ and $\RSym$ are $A^\dagger=A$ and $A^*=A^{\mathsf T}=A$,
respectively.
\item For $e$, use $\mathsf E,\mathsf P,\mathsf P_{\mathrm O}$ for
$\EE,\PP,\PTO$, respectively. See \eqref{eq:ER-determinant-test}
and \eqref{eq:PT-orthogonal-projector} for the two outer tests.
\item For $j$, use $\mathsf J$ for $\mathcal J$ and $\mathsf O$
for $\JO$. For $\JS$ require a real symmetric coefficient of full
rank in the matched adjoint equations of \cref{tab:matched-tests}.
The last level is the Hermitian test above.
\item For $u$, use $\mathsf U$ and $\mathsf U_{\mathrm S}$ from
\eqref{eq:UA-trace} and \eqref{eq:UAp-finite-predicate} for
$\UA$ and $\US$. The $\UO$ row of \cref{tab:matched-tests}
requires a real solution of full rank. The bottom uses $\mathsf P_{\mathrm O}$.
\item For $v$, the three transpose rows of \cref{tab:matched-tests}
test $\VT,\VS,\VO$ in the full, symmetric and real solution spaces.
The bottom requires $A^{\mathsf T}=A$.
\end{itemize}
On either diamond use the disjunction of the arm tests for the
union and their conjunction for the double frame. A cell involving
$\RSym$ always equals $\RSym$. For $\HH$ the analogous reduction
depends on whether the other factor contains every Hermitian matrix.

\paragraph{All positive intersections are nonempty.}
For every $n\geq1$, the common witness
\begin{equation}
 \wmat{633B|3}(n)=D_n=\diag(1,\ldots,n)\in\RSym
  \subseteq\RR\cap\EE\cap\mathcal J\cap\UA\cap\VT
 \label{eq:junction-common-diagonal}
\end{equation}
is real symmetric. The identity supplies all the required
witnesses, including a positive diagonal metric. Thus every
positive intersection of the twenty-one classes is nonempty.
Sharp thresholds concern the differences obtained by also excluding
one or more classes.
\paragraph{The common witness extension rule.}
\label{sec:witness-extension-rule}
Adjoin distinct real scalars outside the original spectrum.
For the witnesses in $\GG$ this also separates conjugate spectra.
The Sylvester equation forces all conjugation, adjoint and
transpose intertwiners to be block diagonal. Their required
properties restrict to each block and conversely combine by
direct sum. The same argument applies to positive metrics, including
diagonal ones. The scalar blocks are Hermitian and semisimple, so
they preserve the spectral tests, including the nonzero-root test
for $\Nzero$. Thus the entire five-digit position is unchanged.
Here the original block is kept fixed. Shifting that block can
change its membership in $\Nzero$.
In each local witness key, \emph{Witness size} records the size of the
displayed construction. A larger projected region may already occur
in a smaller dimension; only an explicitly stated minimum or sharp
threshold asserts the first possible size.

\paragraph{Common input predicates.}
\label{sec:eight-intersections}
\begin{equation}
\begin{aligned}
 \mathsf P(A):\quad&\exists E\in M_n(\R):\quad
 E^2=E,\quad [X,E]=0,\quad Y=EY+YE,\\
 \mathsf J(A):\quad&\exists F=F^\dagger:\quad
 F^2=F,\quad[H,F]=0,\quad G=FG+GF,\\
 \mathsf O(A):\quad&\exists O\in M_n(\R):\quad
 OO^{\mathsf{T}}=I,\quad XO=OX^{\mathsf{T}},\quad YO=-OY^{\mathsf{T}},\\
 \mathsf L(A):\quad&s_1,\ldots,s_n\in\R,\quad\MM(A)\succeq0,\\
 \mathsf D(A):\quad&q_A(A)=0,\qquad
 q_A=\frac{\chi_A}{\gcd(\chi_A,\chi_A')}.
\end{aligned}
\label{eq:eight-predicates}
\end{equation}
Here $X,Y$ are the entrywise parts and $H,G$ the Hermitian parts
from \eqref{eq:real-imag}--\eqref{eq:hermitian-parts}; they must
not be interchanged. Trace reality is part of $\mathsf L$ and makes $\MM$ real symmetric.
In comparisons with the transpose branch, membership in $\VT$
alone gives no trace reality. Apply $\mathsf L$ in full unless
another test has already placed the matrix in $\CC$.

The first predicate is equivalent to real involutory parity by
$\mathcal P=I-2E$. The real idempotent $E$ need not be symmetric.
The second gives the Hermitian involutory metric $M=I-2F$.
Its metric equation is equivalent to $[M,H]=0$ and $MG+GM=0$.
The witnesses $\mathcal P$ and $M$ may differ even when both
predicates hold. The third is exactly the real orthogonal adjoint
condition, without imposing $O^2=I$. All three are finite real
polynomial feasibility conditions. The last two are the proved
real-spectrum and diagonalizability tests.

\paragraph{Reading intersections from inclusive codes.}
\label{sec:intersection-label-glossary}
We use the selectors of \cref{sec:witness-code-convention}, in the
fixed order $(s,e,j,u\mid v)$. The set $\mathcal A[\gamma]$ consists of
matrices in $\GG$ satisfying $\gamma$. In the grids plain
digits select levels, a square or circle requires the indicated
arm, and the final dot leaves the transpose coordinate free. For example,
\begin{equation}
 \begin{aligned}
 \cset{3100|.}&=\QQ\cap\EE,&
 \cset{5100|.}&=\HH\cap\EE,\\
 \cset{0110|.}&=\EE\cap\mathcal J,&
 \cset{0120|.}&=\EE\cap\JO.
 \end{aligned}
 \label{eq:ER-intersection-labels}
\end{equation}
The same notation covers the other branch pairs:
\begin{equation}
 \begin{aligned}
 \cset{3200|.}&=\QQ\cap\PP,&
 \cset{3020|.}&=\QQ\cap\JO,\\
 \cset{5300|.}&=\HH\cap\PTO,&
 \cset{300S|.}&=\QQ\cap\US.
 \end{aligned}
 \label{eq:expanded-pair-labels}
\end{equation}
In grids and Euler diagrams a plain code abbreviates the selected
set $\mathcal A[\gamma]$; it does not name an exact sector or a witness.
The row and column classes determine each grid entry.
Statements and proofs normally display the class intersections
explicitly; longer comparisons may retain $\mathcal A[\gamma]$.

To intersect two selectors, intersect the allowed sets of values
in each slot. On a chain this takes the maximum of two lower
bounds. On a diamond the square and circle together require both
arms. For instance,
\[
 \cset{000S|.}\cap\cset{000O|.}=\cset{000B|.}.
\]
Additional implications can identify different selectors. For example,
$\cset{5200|.}=\cset{5300|.}$ because
$\HH\cap\PP=\HH\cap\PTO$.
The corresponding universal containments include
\begin{equation}
 \begin{aligned}
 \HH\cap\EE&\subseteq\QQ\cap\EE\cap\JO,\\
 \QQ\cap\EE&\subseteq\RR\cap\EE,&
 \EE\cap\JO&\subseteq\EE\cap\mathcal J,\\
 \mathcal X\cap\PP&\subseteq\mathcal X\cap\EE
   &&(\mathcal X\in\{\QQ,\RR,\mathcal J,\JO\}).
 \end{aligned}
 \label{eq:ER-intersection-inclusions}
\end{equation}
Requiring $v=3$ additionally imposes complex symmetry. Thus
$\cset{3000|3}=\QQ\cap\CSym$.
Since these five-slot selectors have ambient class $\GG$, intersections
such as $\CC\cap\CSym$ that may extend outside $\GG$ are written
explicitly.

\Needspace{13\baselineskip}
\paragraph{Common lower bounds for the four tests at $\GG$.}
The ten pair-only and triple-only rows of
\cref{tab:junction-four-witnesses} specify all four indicators.
Small-dimensional inclusions already give their lower bounds.
The branch comparisons below supply the witnesses that attain
them.

\begin{lemma}[Lower bounds for the pair-only and triple-only sectors]
\label{lem:junction-pair-triple-lower-bounds}
None of the ten pair-only and triple-only sectors in
\cref{tab:junction-four-witnesses} occurs below its listed size:
the lower bounds are two for three sectors, three for four sectors,
and four for the remaining three sectors.
\end{lemma}
\begin{proof}
At $n=1$ the four
classes coincide, excluding every pair-only and triple-only pattern.
For $n\leq2$, $\mathcal J=\UA=\GG$, so every pattern with either
of these two bits zero is impossible. These observations give the
lower bound three for the four rows with listed size three, and
the lower bound two for the three rows with listed size two.
For $n\leq3$, $\mathcal J\subseteq\UA$, so the three patterns
with $\mathcal J=1$, $\UA=0$ require size at least four.
\end{proof}

\subsection{Shared endpoints and within-branch reductions}
\label{sec:shared-endpoint-pairs}
The smaller of two comparable classes is their intersection.
Among the classes on a single line of \eqref{eq:gi-five-branches},
the only potentially incomparable pairs are the two pairs of arms,
$(\US,\UO)$ and $(\VS,\VO)$. Their overlaps are determined in
\cref{sec:diamond-intersections}.
For $n=2,3$, the identities $\UA=\US$ and $\VT=\VS$ imply
$\UO\subseteq\US$ and $\VO\subseteq\VS$. The orthogonal tests
still distinguish matrices within these two parents, as
\cref{tab:diamond-minima} shows.

\subsubsection{Hermitian and real-symmetric endpoints}
By \eqref{eq:diagonal-metric-orbits} and the spectral theorem,
\begin{equation}
 \QD\cap\CSym=\HH\cap\CSym=\RSym,\qquad
 \HH\cap\VT=\HH\cap\VS=\HH,\qquad
 \HH\cap\VO=\HH\cap\UO=\HH\cap\EE .
 \label{eq:gi-rv-endpoints}
\end{equation}
For the first equality write the diagonal metric as $\diag(d_i)$.
Symmetry gives $d_i a_{ij}=d_j a_{ij}^*$. For $a_{ij}\ne0$,
taking absolute values gives $d_i=d_j$, hence $a_{ij}$ is real.
For the second equality, a Hermitian matrix $A=UDU^\dagger$
with $D$ real diagonal admits the symmetric unitary transpose
coefficient $UU^{\mathsf T}$. For the third, $A^*=A^{\mathsf T}$
on $\HH$, and both $A$ and $A^*$ are Hermitian. Hence the two
matched equations for a conjugation coefficient coincide.
Apply \cref{thm:matched-polar} to any real invertible solution.
Every pair with $\RSym$ reduces to $\RSym$. For the other
Hermitian intersections one has
\[
 \begin{aligned}
 \HH\cap\mathcal X&=\HH
  &&(\mathcal X=\CC,\GG,\RR,\Nzero,\QQ,\QD,\mathcal J,\JO,\JS,\UA,\US,\VT,\VS),\\
 \HH\cap\EE&=\HH\cap\UO=\HH\cap\VO,\\
 \HH\cap\PP&=\HH\cap\PTO,\qquad \HH\cap\CSym=\RSym .
 \end{aligned}
\]
The parity equality follows from \cref{lem:polar-parity}.
On $\HH$, the symmetric arm $\US$ is automatic and both
orthogonal tests select $\HH\cap\EE$.
At size two every Hermitian matrix belongs to $\PTO$, so both
orthogonal tests hold. At three the Hermitian triangle
$\wmat{503S|S}$ of \cref{ex:hermitian-triangle} lies outside
$\EE$ and fails both tests by \eqref{eq:gi-rv-endpoints}.
This explains the part of $\HH$ cut off by the inner dashed
circle in \cref{fig:Euler-J-U}(b).
A different question is when $\HH\cap\EE$ first exceeds
$\HH\cap\PTO$. We show next that the first size is eight.

\subsubsection{The Hermitian gap at size eight}
We first relate the fixed-coordinate question to the transpose
branch. The map $X+\mathrm iY\mapsto X+Y$ is a real-linear bijection
from $\HH$ onto $M_n(\R)$. Its inverse takes the symmetric and
skew-symmetric parts of a real matrix as $X$ and $Y$, respectively.

\begin{proposition}[Hermitian real-parity problem as a transpose problem]
\label{prop:Hermitian-transpose-bridge}
Let $A=X+\mathrm iY$ be Hermitian and put $T=X+Y\in M_n(\R)$,
where $X^{\mathsf T}=X$ and $Y^{\mathsf T}=-Y$. Then
\begin{equation}
 \begin{split}
 A\in\EE&\iff T\in\VT,\\
 A\in\PP&\iff A\in\PTO\iff T\in\VS.
 \end{split}
 \label{eq:Hermitian-transpose-bridge}
\end{equation}
Here $T\in\VT$ means unitary equivalence to the transpose (UET)
and $T\in\VS$ means unitary equivalence to a complex symmetric
matrix (UECSM). The equivalences hold in every dimension.
\end{proposition}
\begin{proof}
If a real invertible $S$ commutes with $X$ and anticommutes with
$Y$, its transpose has the same properties. Thus $S^{\mathsf T}S$
commutes with $X,Y$, and the real orthogonal polar factor
$O=S(S^{\mathsf T}S)^{-1/2}$ satisfies
$XO=OX$, $YO=-OY$. Consequently $TO=OT^{\mathsf T}$.

Conversely, suppose $TU=UT^{\mathsf T}$ with $U$ unitary. Since
$T$ is real, taking adjoints and multiplying by $U$ gives
$T^{\mathsf T}U=UT$. Write $U=E+\mathrm iF$ with $E,F$ real.
Both $E,F$ satisfy both intertwining equations. The polynomial
$\det(E+tF)$ is not identically zero, since its value at
$t=\mathrm i$ is $\det U\ne0$. Choose a real $t$ for which
$R=E+tF$ is invertible. The two equations imply that
$R^{\mathsf T}R$ commutes with $T^{\mathsf T}$, so the real
orthogonal polar factor $O=R(R^{\mathsf T}R)^{-1/2}$ satisfies
$TO=OT^{\mathsf T}$. Transposing this orthogonal similarity
also gives $T^{\mathsf T}O=OT$. Adding and subtracting yields
$XO=OX$ and $YO=-OY$. Thus $A\in\EE$.

For the second equivalence, a real orthogonal involution
$\mathcal P$ is a symmetric unitary matrix. The equation
$T\mathcal P=\mathcal PT^{\mathsf T}$ implies UECSM by
\cite[Lemma~3.3]{GarciaTener}. Conversely, that lemma gives a
\emph{symmetric unitary} $U$ with $TU=UT^{\mathsf T}$ if $T$
is UECSM. Its conjugate equation and $U^*=U^{-1}$ give
$T^{\mathsf T}U=UT$. Hence $U^2$ commutes with $T,T^{\mathsf T}$.
By polynomial interpolation on the finite spectrum of the unitary
$U^2$, choose a unitary $W=f(U^2)$ with $W^2=U^2$. It commutes
with $T,T^{\mathsf T},U$. Therefore
\[
 \mathcal P=UW^{-1},\qquad \mathcal P^2=I,\qquad
 T\mathcal P=\mathcal PT^{\mathsf T}.
\]
As a polynomial in the symmetric matrix $U$, $\mathcal P$ is
symmetric; as a unitary involution, it is Hermitian. It is
therefore real and orthogonal. Splitting the last equation into
its symmetric and skew-symmetric parts proves $A\in\PTO$.

Finally, if $A\in\PP\cap\HH$, apply polar normalization to
its real involution $S$. For $C=S^{\mathsf T}S$ one has
$SCS=C^{-1}$, so $O=SC^{-1/2}$ also satisfies $O^2=I$.
It retains the commutation and anticommutation relations, proving
$\PP\cap\HH=\PTO\cap\HH$ without a dimension restriction.
\end{proof}

By the preceding reduction, the equality $\VT=\VS$ through size
seven \cite[Corollary~2.3 and Lemma~3.3]{GarciaTener} gives the
following threshold. The real counterexample of
\cite[Example~3]{VermeerOrthogonal} gives the converse separation
at eight by the inverse map. We also give a direct proof by phases,
related to the argument in \cite[Lemma~6.2]{GarciaTener}, to locate
the obstruction in the negative-square sector.

\begin{theorem}[Hermitian real-conjugate-symmetric matrices have orthogonal parity through seven]
\label{thm:ER-H-seven-collapse}
For every $n\leq7$,
\begin{equation}
 \boxed{\EE\cap\HH=\PP\cap\HH=\PTO\cap\HH.}
 \label{eq:ER-H-seven-collapse}
\end{equation}
For every $n\geq8$ we have $\HH\cap\PP\subsetneq\HH\cap\EE$, as witnessed
by \cref{ex:ER-H-eight} and its disjoint real scalar extensions.
Thus eight is the exact first dimension of the Hermitian gap.
\end{theorem}
\begin{proof}
Let $A=X+\mathrm iY\in\EE\cap\HH$, so $X^{\mathsf T}=X$ and
$Y^{\mathsf T}=-Y$. If a real invertible $S$ commutes with $X$
and anticommutes with $Y$, its transpose does too. Hence
$S^{\mathsf T}S$ commutes with both parts, and its real orthogonal
polar factor $O=S(S^{\mathsf T}S)^{-1/2}$ retains the two relations.

Since $O^2$ commutes with $X,Y$, its real orthogonal spectral
decomposition reduces both parts. On the orthogonal complement of
$W=\ker(O^2+I)$ there is no negative-real square eigenvalue:
the only negative-real point on the unit circle is $-1$.
The principal root of $O^2$ is real orthogonal there, and
$O(O^2)^{-1/2}$ is an orthogonal involution supplying PT.
On $W$, $J=O|_W$ is an orthogonal complex structure with $J^2=-I$.
It remains to replace this negative-square witness when
$\dim_{\R}W=2m\leq6$.

Use auxiliary complex coordinates on this real space with $J$
acting as multiplication by $\mathrm i$. The symmetric real
operator $X$ is complex-linear Hermitian and can be diagonalized
by a unitary change of these coordinates. That change is real
orthogonal on $W$. In this basis,
\begin{equation}
 Xz=\diag(\lambda_1,\ldots,\lambda_m)z,\qquad
 Yz=Cz^*,\qquad C^{\mathsf T}=-C.
 \label{eq:ER-H-phase-form}
\end{equation}
The last identity is precisely the real skew-symmetry of the
antilinear operator $Y$. In particular its diagonal entries vanish.
Repeated $\lambda_j$ cause no difficulty: any unitary diagonalizing
basis retains this skew-symmetry.

Seek a real orthogonal reflection in each complex coordinate,
\begin{equation}
 (\mathcal Pz)_j=d_jz_j^*,\qquad |d_j|=1.
 \label{eq:ER-H-phase-parity}
\end{equation}
It automatically squares to $I$ and commutes with $X$.
Anticommutation with $Y$ is equivalent to
\begin{equation}
 d_id_j=\rho_{ij}:=-\frac{C_{ij}}{C_{ij}^*}
 \quad\text{whenever }C_{ij}\ne0.
 \label{eq:ER-H-phase-equations}
\end{equation}
There is one equation per edge in a graph with at most three vertices,
and no diagonal equation. Every component is a tree or a triangle.
On a tree choose one unit phase freely and propagate the others by
$d_j=\rho_{ij}/d_i$. On a triangle choose
\begin{equation}
 d_1^2=\rho_{12}\rho_{13}/\rho_{23},\qquad
 d_2=\rho_{12}/d_1,\qquad d_3=\rho_{13}/d_1.
 \label{eq:ER-H-triangle-solution}
\end{equation}
A unit-modulus square root always exists, and these values satisfy
all three equations. Zero edges merely remove constraints.
Thus a real orthogonal involution exists on $W$ in every case.
The auxiliary conjugation in \eqref{eq:ER-H-phase-parity} is a
real orthogonal map of $W$; it is not an additional assumption
about the fixed conjugation on $\C^n$.

Combine it with the orthogonal parity on $W^\perp$ and transform
back by the real orthogonal basis change. This gives an actual
real orthogonal matrix satisfying $\mathcal PX=X\mathcal P$ and
$\mathcal PY=-Y\mathcal P$, hence a member of $\PTO$ in the
original matrix coordinates. For $n\leq7$, every negative-square
part has size at most six, so the construction exhausts the
possible blocks. The reverse inclusion follows from
$\PTO\subseteq\PP\subseteq\EE$. The eight-level example below
proves sharpness.
\end{proof}

\begin{example}[A Hermitian matrix with real conjugation symmetry and no real parity]
\label{ex:ER-H-eight}
The transpose results of \cite{VermeerOrthogonal,GarciaTener}
give existence at eight via \cref{prop:Hermitian-transpose-bridge}.
For later constructions we need a representative with explicit entries.
Let $Z_0=\diag(1,-1)$, $W_0=\left(\begin{smallmatrix}0&1\\1&0\end{smallmatrix}\right)$ and $J_0=\left(\begin{smallmatrix}0&1\\-1&0\end{smallmatrix}\right)$. Put
$X=\diag(I_2,2I_2,3I_2,4I_2)$, and define a real skew-symmetric
$8\times8$ block matrix by
\begin{equation}
 \begin{gathered}
 Y_{ii}=0,\qquad Y_{ij}=Z_0\quad(i<j,\ (i,j)\ne(3,4)),\\
 Y_{34}=W_0,\qquad Y_{ji}=-Y_{ij}^{\mathsf T}\quad(i<j).
 \end{gathered}
 \label{eq:ER-H-eight-blocks}
\end{equation}
For any real $\epsilon\ne0$, $\wmat{513B|B}=X+\mathrm{i}\epsilon Y$ is Hermitian.
The real $S=I_4\otimes J_0$ commutes with $X$, anticommutes with
$Y$, and squares to $-I$. Therefore $\wmat{513B|B}\in (\HH\cap\EE)\subseteq (\QQ\cap\EE)\cap (\EE\cap\JO)$.

In fact its entire real conjugation-intertwiner space is one-dimensional.
Commutation with $X$ forces $R=\diag(R_1,R_2,R_3,R_4)$.
A $Z_0$ edge gives $R_j=-Z_0R_iZ_0$. The $Z_0$ triangle on vertices
$1,2,3$ therefore forces $R_1=R_2=R_3$ and
$R_1Z_0=-Z_0R_1$; edge $14$ also gives $R_4=R_1$.
The remaining $W_0$ edge requires $R_1W_0=-W_0R_1$.
These two anticommutations force $R_i=bJ_0$ for a common real $b$.
Thus every invertible real intertwiner has square $-b^2I$, and
none is an involution. Hence $\wmat{513B|B}\notin\PP$, without restricting
the candidate parity to an orthogonal one.
\end{example}

\subsubsection{Complex-symmetric intersections}
The endpoint $\CSym$ permits further reductions.
\begin{center}\small
\begin{tabular}{@{}lc@{}}
\toprule Other class & Intersection with $\CSym$\\\midrule
$\CC,\GG,\RR,\Nzero,\QQ$ & $\CC\cap\CSym,\loc{0000|3},\loc{1000|3},\loc{2000|3},\loc{3000|3}$ respectively\\
$\QD,\HH,\RSym$ & $\RSym$\\
$\EE,\mathcal J,\JO,\UA,\UO$ & $\loc{0010|3}$\\
$\PP,\PTO,\JS,\US$ & $\loc{0300|3}$\\
$\VT,\VS,\VO$ & $\CSym$\\\bottomrule
\end{tabular}
\end{center}
For $(\CSym\cap\CC),(\CSym\cap\GG),(\CSym\cap\RR),(\CSym\cap\QQ)$, add $A^{\mathsf T}=A$ to the named
coefficient, generalized-symmetry, spectral, or positive-metric test.
For $\CSym\cap\mathcal J$ add complex symmetry to $\mathsf J$ (equivalently
$\mathsf O$ or $\mathsf E$); for $\CSym\cap\PTO$ add it to $\mathsf P_{\mathrm O}$
(equivalently $\mathsf P$ or, under complex symmetry,
$\mathsf U_{\mathrm S}$). The last equivalence and the sharp
symmetric antiunitary square gap are proved in
\cref{prop:symmetric-US-parity}.
The additional diagonal-metric reduction follows from
\eqref{eq:gi-rv-endpoints} and the $\JS$ row from
\eqref{eq:symmetric-PT-orthogonal}. The polar identities used in
the transpose comparisons are proved next.

\begin{proposition}[Shared Hermitian and complex-symmetric regions]
\label{prop:expanded-intersection-identities}
\label{prop:symmetric-parity}
In every dimension,
\begin{align}
 \HH\cap\PP&=\HH\cap\PTO,\\
 \CSym\cap\PP&=\CSym\cap\PTO
                    \subseteq\CSym\cap\JO=\CSym\cap\mathcal J.
 \label{eq:expanded-symmetric-identities}
\end{align}
For $n\leq3$, the inclusion on the second line is equality.
For every $n\geq4$ it is strict.
\end{proposition}
\begin{proof}
\Cref{lem:polar-parity} proves the first equality and the parity
equality on the second line, with the signature refinement, and its
last assertion gives the inclusion in $\CSym\cap\JO$.

For the reverse inclusion on the adjoint side, $A$ and
$A^\dagger=A^*$ are both symmetric, so real orthogonal similarity
already follows from unitary similarity by
\cite[Lemma~3.2]{OLoughlinDimension}. Here is a direct argument.
Let $A\in\CSym\cap\mathcal J$. A unitary intertwiner $U$
with $AU=UA^\dagger$ also satisfies $A^\dagger U=UA$. Since now
$A=X+\mathrm{i}Y$ with $X,Y$ real symmetric, addition and subtraction
give $XU=UX$ and $YU=-UY$. Write $U=V+\mathrm{i}W$, with $V,W$ real.
The real polynomial $\det(V+tW)$ is nonzero at $t=\mathrm{i}$ and hence
is not identically zero. For some real $t$, $R_0=V+tW$ is invertible
and has the same two intertwining properties. As above $R_0^{\mathsf{T}}R_0$
commutes with $X,Y$, so its orthogonal polar factor is a real
orthogonal adjoint intertwiner. This proves
$\CSym\cap\mathcal J=\CSym\cap\JO$; involutivity of this factor has
not been assumed.

For $n=2,3$, the orthogonal canonical-form alternatives in
\cref{sec:JO-fixed-blocks} leave only symmetric involutions,
Hermitian cases, and quarter-turn blocks. The first two give
orthogonal parity immediately. In a complex-symmetric quarter-turn
block the matrix is $\alpha I_2+\mathrm{i}Y_0$, where $Y_0$ is real
symmetric and traceless. A real orthogonal reflection anticommutes
with $Y_0$: diagonalize $Y_0$ to $\diag(y,-y)$ and exchange the two
coordinates. Combine that reflection with either sign on a remaining
one-dimensional block. This supplies an orthogonal involution.
The case $n=1$ is immediate.

For strictness in dimension four, let
\begin{equation}
 \begin{gathered}
 X=\diag(0,0,1,1),\qquad
 Y=\begin{pmatrix}Z&Z\\Z&W\end{pmatrix},\\
 Z=\begin{pmatrix}1&0\\0&-1\end{pmatrix},\quad
 W=\begin{pmatrix}0&1\\1&0\end{pmatrix},\quad \wmat{012O|3}=X+\mathrm{i}Y.
 \end{gathered}
 \label{eq:intersection-four-obstruction}
\end{equation}
Then $(\wmat{012O|3})^{\mathsf{T}}=\wmat{012O|3}$ and $O=J_0\oplus J_0$ is a real orthogonal
adjoint intertwiner, with $J_0=\left(\begin{smallmatrix}0&1\\-1&0\end{smallmatrix}\right)$.
Every real candidate parity commuting with $X$ is block diagonal,
$R=R_1\oplus R_2$. Anticommutation with $Y$ gives
$R_1Z=-ZR_1$, $R_2W=-WR_2$, and $R_1Z=-ZR_2$.
These force $R_1=R_2=tJ_0$. Thus $R^2=-t^2I$, which cannot be $I$.
So $\wmat{012O|3}\in\CSym\cap\JO$ but $\wmat{012O|3}\notin\PP$.
A direct spectral check gives
\[
 \tr\bigl((\wmat{012O|3}-\tfrac12 I)^2\bigr)
 =\tr\bigl((X-\tfrac12 I)^2\bigr)-\tr(Y^2)=1-8=-7,
\]
since $\tr((X-\tfrac12 I)Y)=0$. A real spectrum would make
this sum of squared deviations nonnegative.
Appending distinct real scalar blocks outside $\spec \wmat{012O|3}$ preserves
this obstruction: the disjoint spectra force any parity intertwiner
to be block diagonal. This proves strictness for every $n\geq4$.
\end{proof}
The four-level obstruction also has a commuting antiunitary map
$(J_0\oplus J_0)K$ whose square is $-I$. Such a map is a different
structure from the involutory PT symmetry used here; the Jordan
consequences of the negative square are discussed in \cite{Scolarici}.

Every class in \cref{fig:hierarchy} contains $\RSym$. With
$\mathfrak C$ the set of twenty-one labels, we have
\begin{equation}
 \boxed{\bigcap_{\mathcal X\in\mathfrak C}\mathcal X=\RSym,\qquad
 \bigcap_{\mathcal X\in\mathfrak C\setminus\{\CSym,\RSym\}}\mathcal X
 =\HH\cap\PTO.}
 \label{eq:expanded-common-core}
\end{equation}
Indeed, the second selection includes both $\HH$ and $\PTO$.
Their common part satisfies every other requirement in that
selection by inclusion, except possibly $\VO$. For a Hermitian
matrix, $A^*=A^{\mathsf T}$, so the orthogonal parity implements
transposition as well. The second intersection contains nonreal
Hermitian matrices such as $\sigma_y$ at size two.

Since $A^\dagger=A^*$ for $A\in\CSym$, the two unitary tests give
\begin{equation}
 \boxed{\UA\cap\CSym=\mathcal J\cap\CSym.}
 \label{eq:UA-symmetric-intersection}
\end{equation}
Away from complex symmetry the two unitary tests can differ, and
$\JO$ remains a separate constraint.

\paragraph{The complex-symmetric endpoint.}
There is an exact all-dimensional identity
\begin{equation}
 \boxed{\CSym\cap\EE
       =\CSym\cap\JO=\CSym\cap\mathcal J.}
 \label{eq:ER-symmetric-identity}
\end{equation}
Indeed, for $X,Y$ real symmetric and $S$ real invertible with
$XS=SX$, $YS=-SY$, transposition shows that $S^{\mathsf T}$
has the same relations. Thus $S^{\mathsf T}S$ commutes with $X,Y$,
and the real orthogonal polar factor of $S$ is an adjoint
intertwiner because $A^*=A^\dagger$. Conversely a real orthogonal
adjoint intertwiner is the required real conjugation intertwiner.
The equality involving $\CSym\cap\mathcal J$ is proved in
\cref{prop:expanded-intersection-identities}.
For $n\leq3$ this is also $\CSym\cap\PTO$; the four-level obstruction in
\eqref{eq:intersection-four-obstruction} separates it from $\CSym\cap\PTO$
for every $n\geq4$.

\begin{proposition}[Complex symmetry reduces involutory antiunitarity to real orthogonal parity]
\label{prop:symmetric-US-parity}
In every dimension,
\begin{equation}
 \boxed{\CSym\cap\US=\CSym\cap\PTO
        =\CSym\cap\PP.}
 \label{eq:symmetric-US-parity}
\end{equation}
Consequently,
\begin{equation}
 (\CSym\cap\UA)\setminus\US=(\CSym\cap\mathcal J)\setminus (\CSym\cap\PTO)
 \begin{cases}
 =\varnothing,&n\leq3,\\
 \ne\varnothing,&n\geq4.
 \end{cases}
 \label{eq:symmetric-antiunitary-sharp-gap}
\end{equation}
Thus the symmetric antiunitary square gap first occurs at dimension four.
\end{proposition}
\begin{proof}
Let $A=X+\mathrm iY$ be complex symmetric, so $X,Y$ are real
symmetric. Suppose $A\in\US$ and choose a symmetric unitary $U$
with $AU=UA^*$. Since $A^*=A^\dagger$, this is
$AU=UA^\dagger$. Taking adjoints and using unitarity gives
$A^\dagger U=UA$. Adding and subtracting the two equations yields
\[
 XU=UX,\qquad YU=-UY.
\]
Write $U=V+\mathrm iW$. Symmetry of $U$ makes $V,W$ real
symmetric, and both commute with $X$ and anticommute with $Y$.
The real polynomial $p(t)=\det(V+tW)$ is not identically zero,
because $p(\mathrm i)=\det U\ne0$. Choose $t\in\R$ with
$p(t)\ne0$ and put $R=V+tW$. Then $R$ is real symmetric and
invertible, $XR=RX$, and $YR=-RY$.

Set $|R|=(R^2)^{1/2}$ and $\mathcal P=R|R|^{-1}$.
Both $X$ and $Y$ commute with $R^2$ and hence with $|R|$.
The spectral theorem for the real symmetric $R$ therefore gives
\[
 \mathcal P\in M_n(\R),\qquad
 \mathcal P^{\mathsf T}=\mathcal P,\qquad
 \mathcal P^2=I,\qquad
 X\mathcal P=\mathcal P X,\qquad
 Y\mathcal P=-\mathcal P Y.
\]
Thus $A\mathcal P=\mathcal P A^*$ with real orthogonal involutory
parity, proving $A\in\PTO$. Conversely any such parity is a
symmetric unitary coefficient of a commuting antiunitary involution,
so $\PTO\subseteq\US$. The PT equality was proved in
\cref{prop:expanded-intersection-identities}.

Finally, \eqref{eq:UA-symmetric-intersection} identifies
$\CSym\cap\UA=(\CSym\cap\mathcal J)$. The already proved equality $\CSym\cap\mathcal J=\CSym\cap\PTO$
through dimension three, and the four-level obstruction
\eqref{eq:intersection-four-obstruction} in $(\CSym\cap\mathcal J)\setminus (\CSym\cap\PTO)$,
give the stated sharp threshold. Disjoint real scalar extensions
preserve both symmetry and the exclusion for every larger size.
\end{proof}

\paragraph{Small-dimensional complex-symmetric refinements.}
For complex-symmetric matrices the additional low-dimensional identities are
\begin{align}
 n=2:\quad&\CSym\cap\CC=\CSym\cap\GG=\CSym\cap\mathcal J=\CSym\cap\PTO,\\
 n=3:\quad&\CSym\cap\CC=\CSym\cap\GG,\qquad
             \CSym\cap\mathcal J=\CSym\cap\PTO,\\
 n\geq4:\quad&\CSym\cap\PTO\subsetneq\CSym\cap\mathcal J.
 \label{eq:symmetric-dimension-collapse}
\end{align}
The first line uses $\mathcal J=\GG=\CC$ and
\cref{prop:expanded-intersection-identities}. The second uses
$\GG=\CC$ at three. Thus $\CSym\cap\CC=\cset{0000|3}$
at both sizes. By \cref{prop:symmetric-US-parity},
$\CSym\cap\US=\CSym\cap\PTO$ in every dimension.
This common set equals $\CSym\cap\mathcal J$ exactly through
size three.

Already in dimension three,
$\CSym\cap\QQ$ is not contained in $\CSym\cap\PTO$ or $\CSym\cap\mathcal J$. A direct example is
\begin{equation}
 \wmat{3000|3}=\diag(-3\sqrt7,0,3\sqrt7)
       +\mathrm{i}\begin{pmatrix}1&4&4\\4&-2&4\\4&4&1\end{pmatrix}.
 \label{eq:symmetric-Q-outside-PT-three}
\end{equation}
It is symmetric, $\tr \wmat{3000|3}=0$, $\tr (\wmat{3000|3})^2=24$, and $\tr (\wmat{3000|3})^3=0$,
so its characteristic polynomial is $t^3-12t$ and its eigenvalues
are the distinct real numbers $0,\pm2\sqrt3$.
Any real parity commuting with its distinct diagonal real part must
be diagonal. Its imaginary part has three nonzero diagonal entries,
so anticommutation forces that parity to be zero. Consequently
$\wmat{3000|3}\in\CSym\cap\QQ\subseteq\CSym\cap\GG$ but
$\wmat{3000|3}\notin\CSym\cap\PTO=\CSym\cap\mathcal J$.
This is an explicit obstruction, independent of parameter counting.
For $n\geq4$, the symmetric mismatch example
\begin{equation}
 A_{\mathrm{mis}}=\begin{pmatrix}2\mathrm{i}&1\\1&0\end{pmatrix}
       \oplus(-\mathrm{i}I_2)
 \label{eq:symmetric-Jordan-mismatch}
\end{equation}
has characteristic polynomial $(t^2+1)^2$. The $\mathrm{i}$ eigenvalue
has one Jordan block of size two, whereas $-\mathrm{i}$ has two
blocks of size one. Thus $A_{\mathrm{mis}}\in (\CSym\cap\CC)\setminus (\CSym\cap\GG)$, proving
$(\CSym\cap\GG)\subsetneq (\CSym\cap\CC)$ in dimension four; adjoining disjoint real
scalar blocks gives every larger dimension. Complex symmetry does
not remove the conjugate-Jordan matching requirement.
The Hermitian triangle in \cref{ex:hermitian-triangle} proves
$(\HH\cap\PTO)\subsetneq\HH$ for every $n\geq3$, with disjoint real scalar
extensions in larger dimensions.

\subsection{Main sequence and real conjugation \texorpdfstring{$(s,e)$}{(s,e)}}
\label{sec:branch-pair-R-E}
For $(s,e)$, each of the three real-conjugation tests can be
combined with every spectral level. For example, the $\PP$ column
begins with $\mathsf L\land\mathsf P$. Adding $Aq_A(A)=0$ selects
$\Nzero\cap\PP$, while adding $\mathsf D$ to the first test selects
$\QQ\cap\PP$. For $\QD$ use the diagonal metric criterion.
Replacing $\mathsf P$ by $\mathsf E$ or $\mathsf P_{\mathrm O}$ gives the
other columns. The two PT tests agree on $\HH$ by
\cref{lem:polar-parity}. The exact depths are in \cref{tab:gi-re-full}.
\begin{center}\small
\renewcommand{\arraystretch}{1.28}
\begin{tabular*}{.74\linewidth}{@{\extracolsep{\fill}}lccc@{}}
\toprule
$\cap$ & $\EE$ & $\PP$ & $\PTO$\\\midrule
$\RR$ & $\loc{1100|.}$ & $\loc{1200|.}$ & $\loc{1300|.}$\\
$\Nzero$ & $\loc{2100|.}$ & $\loc{2200|.}$ & $\loc{2300|.}$\\
$\QQ$ & $\loc{3100|.}$ & $\loc{3200|.}$ & $\loc{3300|.}$\\
$\QD$ & $\loc{4100|.}$ & $\loc{4200|.}$ & $\loc{4300|.}$\\
$\HH$ & $\loc{5100|.}$ & $\loc{5300|.}$ & $\loc{5300|.}$\\
$\RSym$ & $\RSym$ & $\RSym$ & $\RSym$\\
\bottomrule
\end{tabular*}
\end{center}

\FloatBarrier
\Needspace{28\baselineskip}
\paragraph{Euler projection at $n=2$.}
\label{sec:Euler-branch-views}\label{sec:Euler-ER}
\label{sec:Euler-R-E}
Keep all three $e$ tests and draw the $s$ contours for
$\RR,\QQ,\HH,\RSym$. This leaves the $\Nzero$ test unresolved
in $\RR\setminus\QQ$ and the $\QD$ test unresolved in
$\QQ\setminus\HH$. In \cref{fig:Euler-two-spectral-PT} the whole
of $\QQ$ lies in $\PP$. Its part outside $\PTO$ distinguishes
the two notions of unbroken PT symmetry.
\begin{figure}[!htbp]
\centering
\begin{tikzpicture}[x=.98cm,y=.98cm,every node/.style={text=black}]
\useasboundingbox (1,0) rectangle (15,8);
\draw[black!30,rounded corners=4pt,line width=.45pt] (1,0) rectangle (15,8);
\node[font=\large] at (2,7) {$\GG$};
\path[draw=eulerR,fill=eulerR,fill opacity=.055,line width=.85pt] (6,4) circle (3);
\path[draw=eulerER,fill=eulerER,fill opacity=.055,line width=.85pt] (8,4) circle (3);
% Clip every fill and its border to the same parent curves.
\begin{scope}
  \clip (8,4) circle (3);
  \path[draw=eulerPT,fill=eulerPT,fill opacity=.065,line width=.9pt] (7.3,4) ellipse [x radius=3,y radius=3.1];
\end{scope}
\begin{scope}
  \clip (7.3,4) ellipse [x radius=3,y radius=3.1];
  \draw[eulerPT,line width=.9pt] (8,4) circle (3);
\end{scope}
\begin{scope}
  \clip (8,4) circle (3);
  \clip (7.3,4) ellipse [x radius=3,y radius=3.1];
  \path[draw=eulerPTO,fill=eulerPTO,fill opacity=.075,line width=.9pt] (7.98,4) ellipse [x radius=2.28,y radius=2.3];
\end{scope}
\begin{scope}
  \clip (7.3,4) ellipse [x radius=3,y radius=3.1];
  \clip (7.98,4) ellipse [x radius=2.28,y radius=2.3];
  \draw[eulerPTO,line width=.9pt] (8,4) circle (3);
\end{scope}
\begin{scope}
  \clip (8,4) circle (3);
  \clip (7.98,4) ellipse [x radius=2.28,y radius=2.3];
  \draw[eulerPTO,line width=.9pt] (7.3,4) ellipse [x radius=3,y radius=3.1];
\end{scope}
\draw[draw=eulerR,dashed,line width=.8pt] (6.8,4) circle (1.7);
\path[draw=eulerH,fill=eulerH,fill opacity=.1,line width=.8pt] (6.8,4) circle (1);
\begin{scope}
  \clip (6.8,4) circle (1);
  \clip (8,4) circle (3);
  \clip (7.3,4) ellipse [x radius=3,y radius=3.1];
  \path[fill=eulerSR,fill opacity=.22] (7.98,4) ellipse [x radius=2.28,y radius=2.3];
\end{scope}
\path[draw=eulerSR,fill=eulerSR,fill opacity=.5,line width=.7pt] (6.8,4) circle (0.5);
\node[font=\large] at (4,4) {$\RR$};
\EulerTag[\small]{\EE}{10.82,6.88}{10.1213,6.1213}
\EulerTag[\small]{\PP}{10.82,1.12}{9.384,1.77}
\EulerTag[\small]{\QQ}{4,2.55}{5.3278,3.15}
\EulerTag[\small]{\HH}{4.08,5.35}{5.934,4.5}
\node at (9.6,4) {$\PTO$};
\node[font=\scriptsize] at (6.8,4) {$\RSym$};
\node[anchor=north west,align=left,text width=3.1cm,font=\small,fill=white,inner sep=5pt] at (11.3,6) {$\loc{1100|.}=\RR\cap\EE$\\[3pt]$\loc{3100|.}=\QQ\cap\EE$\\[3pt]$\loc{1200|.}=\RR\cap\PP$\\[3pt]$\loc{3200|.}=\QQ\cap\PP$\\[3pt]$\loc{1300|.}=\RR\cap\PTO$\\[3pt]$\loc{3300|.}=\QQ\cap\PTO$\\[3pt]$\loc{5100|.}=\HH\cap\EE$\\[3pt]$\loc{5300|.}=\HH\cap\PTO$};
\end{tikzpicture}
\caption{Main sequence and real conjugation branch for $n=2$. $\QQ\subseteq\PP\subseteq\EE$ and $\HH\subseteq\PTO$. The PT and $\EE$ boundaries coincide within $\RR$, so $\cset{1100|.}=\cset{1200|.}$ and $\cset{3100|.}=\cset{3200|.}=\QQ$. The smaller orthogonal-parity PT contour still cuts $\QQ$, allowing the oblique unbroken sector. The real-symmetric core is proper in $\HH$.}
\label{fig:Euler-two-spectral-PT}
\end{figure}
\FloatBarrier

\Needspace{26\baselineskip}
\emph{The same projection for $3\leq n\leq5$.}
In \cref{fig:Euler-ER-spectral-low} the test for $\PP$ now cuts
through $\QQ$. On the larger set $\RR$ the two tests for $\EE$
and $\PP$ still agree, including at defective points.
\begin{figure}[!htbp]
\centering
\begin{tikzpicture}[x=.98cm,y=.98cm,every node/.style={text=black}]
\useasboundingbox (1,0) rectangle (15,8);
\draw[black!30,rounded corners=4pt,line width=.45pt] (1,0) rectangle (15,8);
\node at (2,7) {$\GG$};
\path[draw=eulerR,fill=eulerR,fill opacity=.055,line width=.85pt] (5.5,4) circle (3);
\path[draw=eulerER,fill=eulerER,fill opacity=.055,line width=.85pt] (8,4) circle (3);
% Clip every fill and its border to the same parent curves.
\begin{scope}
  \clip (8,4) circle (3);
  \path[draw=eulerPT,fill=eulerPT,fill opacity=.065,line width=.9pt] (7.3,4) ellipse [x radius=3,y radius=3.1];
\end{scope}
\begin{scope}
  \clip (7.3,4) ellipse [x radius=3,y radius=3.1];
  \draw[eulerPT,line width=.9pt] (8,4) circle (3);
\end{scope}
\begin{scope}
  \clip (8,4) circle (3);
  \clip (7.3,4) ellipse [x radius=3,y radius=3.1];
  \path[draw=eulerPTO,fill=eulerPTO,fill opacity=.075,line width=.9pt] (7.7,4) ellipse [x radius=3.8,y radius=2];
\end{scope}
\begin{scope}
  \clip (7.3,4) ellipse [x radius=3,y radius=3.1];
  \clip (7.7,4) ellipse [x radius=3.8,y radius=2];
  \draw[eulerPTO,line width=.9pt] (8,4) circle (3);
\end{scope}
\begin{scope}
  \clip (8,4) circle (3);
  \clip (7.7,4) ellipse [x radius=3.8,y radius=2];
  \draw[eulerPTO,line width=.9pt] (7.3,4) ellipse [x radius=3,y radius=3.1];
\end{scope}
\draw[draw=eulerR,dashed,line width=.8pt] (5.5,4) circle (2.0);
\path[draw=eulerH,fill=eulerH,fill opacity=.09,line width=.8pt] (5.5,4) circle (1.2);
\begin{scope}
  \clip (5.5,4) circle (1.2);
  \clip (8,4) circle (3);
  \clip (7.3,4) ellipse [x radius=3,y radius=3.1];
  \path[fill=eulerSR,fill opacity=.22] (7.7,4) ellipse [x radius=3.8,y radius=2];
\end{scope}
\path[draw=eulerSR,fill=eulerSR,fill opacity=.5,line width=.7pt] (5.8,4) circle (0.6);
\node at (3,4) {$\RR$};
\EulerTag[\small]{\EE}{10.82,6.88}{10.1213,6.1213}
\node at (3.9,4) {$\QQ$};
\EulerTag[\small]{\HH}{3.15,6.38}{4.5943,4.7873}
\EulerTag[\small]{\PP}{10.82,1.12}{9.384,1.77}
\node at (9.7,4) {$\PTO$};
\node[font=\small] at (5.8,4) {$\RSym$};
\node[anchor=north west,align=left,text width=3.1cm,font=\small,fill=white,inner sep=5pt] at (11.3,6.) {$\loc{1100|.}=\RR\cap\EE$\\[3pt]$\loc{3100|.}=\QQ\cap\EE$\\[3pt]$\loc{1200|.}=\RR\cap\PP$\\[3pt]$\loc{3200|.}=\QQ\cap\PP$\\[3pt]$\loc{1300|.}=\RR\cap\PTO$\\[3pt]$\loc{3300|.}=\QQ\cap\PTO$\\[3pt]$\loc{5100|.}=\HH\cap\EE$\\[3pt]$\loc{5300|.}=\HH\cap\PTO$};
\end{tikzpicture}
\caption{Main sequence and real conjugation branch for $3\leq n\leq5$. The extension of $\EE$ beyond PT lies outside $\RR$: $\cset{1100|.}=\cset{1200|.}$ and $\cset{3100|.}=\cset{3200|.}$. The entire chain $\EE\supseteq\PP\supseteq\PTO$ is shown. Its boundaries coincide within $\HH$ where required by $\cset{5100|.}=\cset{5300|.}$, while $\RSym\subsetneq \cset{5300|.}$.}
\label{fig:Euler-ER-spectral-low}
\end{figure}
\FloatBarrier

\Needspace{26\baselineskip}
\emph{The real-spectrum gap at $n=6,7$.}
Compare the $\EE$ and $\PP$ contours in \cref{fig:Euler-ER-spectral-high}
first inside $\QQ$, then inside $\RR\setminus\QQ$. They separate in
both regions while still agreeing on $\HH$.
\begin{figure}[!htbp]
\centering
\begin{tikzpicture}[x=.98cm,y=.98cm,every node/.style={text=black}]
\useasboundingbox (1,0) rectangle (15,8);
\draw[black!30,rounded corners=4pt,line width=.45pt] (1,0) rectangle (15,8);
\node at (2,7) {$\GG$};
\path[draw=eulerR,fill=eulerR,fill opacity=.055,line width=.85pt] (6,4) circle (3);
\path[draw=eulerER,fill=eulerER,fill opacity=.055,line width=.85pt] (8,4) circle (3);
% Clip every fill and its border to the same parent curves.
\begin{scope}
  \clip (8,4) circle (3);
  \path[draw=eulerPT,fill=eulerPT,fill opacity=.065,line width=.9pt] (8,4) ellipse [x radius=4.2,y radius=2.15];
\end{scope}
\begin{scope}
  \clip (8,4) ellipse [x radius=4.2,y radius=2.15];
  \draw[eulerPT,line width=.9pt] (8,4) circle (3);
\end{scope}
\begin{scope}
  \clip (8,4) circle (3);
  \clip (8,4) ellipse [x radius=4.2,y radius=2.15];
  \clip (7.7,3.4) ellipse [x radius=3.8,y radius=2];
  \path[draw=eulerPTO,fill=eulerPTO,fill opacity=.075,line width=.9pt] (7.7,4.6) ellipse [x radius=3.8,y radius=2];
\end{scope}
\begin{scope}
  \clip (8,4) ellipse [x radius=4.2,y radius=2.15];
  \clip (7.7,3.4) ellipse [x radius=3.8,y radius=2];
  \clip (7.7,4.6) ellipse [x radius=3.8,y radius=2];
  \draw[eulerPTO,line width=.9pt] (8,4) circle (3);
\end{scope}
\begin{scope}
  \clip (8,4) circle (3);
  \clip (7.7,3.4) ellipse [x radius=3.8,y radius=2];
  \clip (7.7,4.6) ellipse [x radius=3.8,y radius=2];
  \draw[eulerPTO,line width=.9pt] (8,4) ellipse [x radius=4.2,y radius=2.15];
\end{scope}
\begin{scope}
  \clip (8,4) circle (3);
  \clip (8,4) ellipse [x radius=4.2,y radius=2.15];
  \clip (7.7,4.6) ellipse [x radius=3.8,y radius=2];
  \draw[eulerPTO,line width=.9pt] (7.7,3.4) ellipse [x radius=3.8,y radius=2];
\end{scope}
\draw[draw=eulerR,dashed,line width=.8pt] (6,4) circle (2.3);
\path[draw=eulerH,fill=eulerH,fill opacity=.09,line width=.8pt] (5.4,4) circle (0.85);
\begin{scope}
  \clip (5.4,4) circle (0.85);
  \clip (8,4) circle (3);
  \clip (8,4) ellipse [x radius=4.2,y radius=2.15];
  \clip (7.7,3.4) ellipse [x radius=3.8,y radius=2];
  \path[fill=eulerSR,fill opacity=.22] (7.7,4.6) ellipse [x radius=3.8,y radius=2];
\end{scope}
\path[draw=eulerSR,fill=eulerSR,fill opacity=.5,line width=.7pt] (5.7,4) circle (0.5);
\EulerTag[\small]{\RR}{2.2,5.4}{3.1809,5.0261}
\node at (8.5,6.5) {$\EE$};
\EulerTag[\small]{\QQ}{2.2,2.6}{3.8387,3.2134}
\EulerTag[\small]{\HH}{3.15,6.38}{4.799,4.601}
\node at (9.5,2.5) {$\PP$};
\node at (10,4) {$\PTO$};
\node[font=\small] at (5.7,4) {$\RSym$};
\node[anchor=north west,align=left,text width=3.1cm,font=\small,fill=white,inner sep=5pt] at (11.3,6) {$\loc{1100|.}=\RR\cap\EE$\\[3pt]$\loc{3100|.}=\QQ\cap\EE$\\[3pt]$\loc{1200|.}=\RR\cap\PP$\\[3pt]$\loc{3200|.}=\QQ\cap\PP$\\[3pt]$\loc{1300|.}=\RR\cap\PTO$\\[3pt]$\loc{3300|.}=\QQ\cap\PTO$\\[3pt]$\loc{5100|.}=\HH\cap\EE$\\[3pt]$\loc{5300|.}=\HH\cap\PTO$};
\end{tikzpicture}
\caption{Main sequence and real conjugation branch for $n=6,7$. The caps of $\EE$ outside PT now meet both $\RR$ and $\QQ$, as certified by $\wcode{210B|-}$ and $\wcode{310B|-}$. However the boundaries still coincide in $\HH$: $\cset{5100|.}=\cset{5300|.}$. The orthogonal-parity PT refinement is present explicitly.}
\label{fig:Euler-ER-spectral-high}
\end{figure}
\FloatBarrier

\Needspace{27\baselineskip}
\emph{The Hermitian gap for $n\geq8$.}
The same four spectral contours in \cref{fig:Euler-spectral-PT}
now distinguish $\HH\cap\EE$ from $\HH\cap\PTO$.
The smaller real-symmetric class remains entirely inside $\PTO$.
\begin{figure}[!htbp]
\centering
\begin{tikzpicture}[x=.98cm,y=.98cm,every node/.style={text=black}]
\useasboundingbox (1,0) rectangle (15,8);
\draw[black!30,rounded corners=4pt,line width=.45pt] (1,0) rectangle (15,8);
\node at (2,7) {$\GG$};
\path[draw=eulerR,fill=eulerR,fill opacity=.055,line width=.85pt] (6,4) circle (3);
\path[draw=eulerER,fill=eulerER,fill opacity=.055,line width=.85pt] (8,4) circle (3);
% Clip every fill and its border to the same parent curves.
\begin{scope}
  \clip (8,4) circle (3);
  \clip (8,4) ellipse [x radius=4.2,y radius=2.15];
  \path[draw=eulerPT,fill=eulerPT,fill opacity=.065,line width=.9pt] (7.7,3.4) ellipse [x radius=3.8,y radius=2];
\end{scope}
\begin{scope}
  \clip (8,4) ellipse [x radius=4.2,y radius=2.15];
  \clip (7.7,3.4) ellipse [x radius=3.8,y radius=2];
  \draw[eulerPT,line width=.9pt] (8,4) circle (3);
\end{scope}
\begin{scope}
  \clip (8,4) circle (3);
  \clip (7.7,3.4) ellipse [x radius=3.8,y radius=2];
  \draw[eulerPT,line width=.9pt] (8,4) ellipse [x radius=4.2,y radius=2.15];
\end{scope}
\begin{scope}
  \clip (8,4) circle (3);
  \clip (8,4) ellipse [x radius=4.2,y radius=2.15];
  \clip (7.7,3.4) ellipse [x radius=3.8,y radius=2];
  \path[draw=eulerPTO,fill=eulerPTO,fill opacity=.075,line width=.9pt] (7.7,4.6) ellipse [x radius=3.8,y radius=2];
\end{scope}
\begin{scope}
  \clip (8,4) ellipse [x radius=4.2,y radius=2.15];
  \clip (7.7,3.4) ellipse [x radius=3.8,y radius=2];
  \clip (7.7,4.6) ellipse [x radius=3.8,y radius=2];
  \draw[eulerPTO,line width=.9pt] (8,4) circle (3);
\end{scope}
\begin{scope}
  \clip (8,4) circle (3);
  \clip (7.7,3.4) ellipse [x radius=3.8,y radius=2];
  \clip (7.7,4.6) ellipse [x radius=3.8,y radius=2];
  \draw[eulerPTO,line width=.9pt] (8,4) ellipse [x radius=4.2,y radius=2.15];
\end{scope}
\begin{scope}
  \clip (8,4) circle (3);
  \clip (8,4) ellipse [x radius=4.2,y radius=2.15];
  \clip (7.7,4.6) ellipse [x radius=3.8,y radius=2];
  \draw[eulerPTO,line width=.9pt] (7.7,3.4) ellipse [x radius=3.8,y radius=2];
\end{scope}
\draw[draw=eulerR,dashed,line width=.8pt] (6,4) circle (2.3);
\path[draw=eulerH,fill=eulerH,fill opacity=.09,line width=.8pt] (5.5,4.4) circle (1.2);
\begin{scope}
  \clip (5.5,4.4) circle (1.2);
  \clip (8,4) circle (3);
  \clip (8,4) ellipse [x radius=4.2,y radius=2.15];
  \clip (7.7,3.4) ellipse [x radius=3.8,y radius=2];
  \path[fill=eulerSR,fill opacity=.22] (7.7,4.6) ellipse [x radius=3.8,y radius=2];
\end{scope}
\path[draw=eulerSR,fill=eulerSR,fill opacity=.5,line width=.7pt] (5.8,4.2) circle (0.5);
\node at (3.3,4) {$\RR$};
\node at (9.5,6) {$\EE$};
\node at (4.5,3) {$\QQ$};
\node at (4.7,4.4) {$\HH$};
\node at (9.5,2.4) {$\PP$};
\node at (10,4.) {$\PTO$};
\node[font=\small] at (5.8,4.2) {$\RSym$};
\node[anchor=north west,align=left,text width=3.1cm,font=\small,fill=white,inner sep=5pt] at (11.3,6) {$\loc{1100|.}=\RR\cap\EE$\\[3pt]$\loc{3100|.}=\QQ\cap\EE$\\[3pt]$\loc{1200|.}=\RR\cap\PP$\\[3pt]$\loc{3200|.}=\QQ\cap\PP$\\[3pt]$\loc{1300|.}=\RR\cap\PTO$\\[3pt]$\loc{3300|.}=\QQ\cap\PTO$\\[3pt]$\loc{5100|.}=\HH\cap\EE$\\[3pt]$\loc{5300|.}=\HH\cap\PTO$};
\end{tikzpicture}
\caption{Main sequence and real conjugation branch for $n\geq8$. Both extra real-spectrum and extra Hermitian regions of $\EE$ can occur. The gray part of $\HH\cap\EE$ outside PT represents $\cset{5100|.}\setminus \cset{5300|.}$; the green part is $\cset{5300|.}=\HH\cap\PP=\HH\cap\PTO$. $\RSym$ is the marked proper core. The sharp thresholds are proved in \cref{prop:ER-six-separations,thm:ER-H-seven-collapse,ex:ER-H-eight}.}
\label{fig:Euler-spectral-PT}
\end{figure}
\FloatBarrier

\paragraph{Spectral restrictions in each column.}
In the displayed projection, passing from $\RR$ to $\QQ$ adds
diagonalizability. Passing from $\QQ$ to $\HH$ requires Hermiticity.
The intervening tests for $\Nzero$ and $\QD$ are treated in
\cref{sec:gi-re-full}. In particular,
\[
 \QQ\cap\mathcal X=(\RR\cap\mathcal X)
                  \cap\{\text{diagonalizable}\},
 \qquad \mathcal X\in\{\EE,\PP,\PTO\}.
\]
For $n\geq2$ the three projected chains are strict:
\[
\begin{gathered}
\cset{5100|.}\subsetneq \cset{3100|.}\subsetneq \cset{1100|.},\\
\cset{5300|.}\subsetneq \cset{3200|.}\subsetneq \cset{1200|.},\\
\cset{5300|.}\subsetneq \cset{3300|.}\subsetneq \cset{1300|.}.
\end{gathered}
\]
The non-Hermitian $\wmat{433B|B}$ separates each Hermitian layer from its
quasi-Hermitian layer, and the defective $\wmat{233B|B}$ separates the
quasi-Hermitian and real-spectrum layers. Both are real and have
orthogonal parity $I$; see \eqref{eq:intersections-two-families}.

\paragraph{From real invertibility to parity and orthogonal parity.}
The horizontal refinements are
\[
\begin{gathered}
\cset{3300|.}\subsetneq \cset{3200|.}\subseteq \cset{3100|.},\\
\cset{1300|.}\subsetneq \cset{1200|.}\subseteq \cset{1100|.},\\
\RSym\subsetneq \cset{5300|.}\subseteq \cset{5100|.},\\
(n\geq2).
\end{gathered}
\]
The first strictness in each spectral row is witnessed by the
oblique $\wmat{321S|S}$ in \eqref{eq:UA-oblique-two}; its simple
real spectrum does not supply orthogonal parity. The Hermitian
row satisfies $\HH\cap\PP=\HH\cap\PTO$ by polar decomposition,
but $\wmat{533B|B}$ in
\eqref{eq:junction-nonreal-Hermitian-witness} shows that this
overlap is larger than $\RSym$.

\paragraph{Antiunitary constraints at the Hermitian endpoint.}
Both $\HH$ and $\PTO$ lie in $\US\subseteq\UA$, so
\[
 \HH\cap\PTO=\HH\cap\PTO\cap\US=\HH\cap\PTO\cap\UA.
\]
Likewise the identity in \cref{prop:hierarchy-real-symmetric-gap}
can be extended without changing its content:
\[
 \RSym=\HH\cap\CSym
       =\HH\cap\CSym\cap\PTO\cap\US\cap\UA.
\]
Adding either antiunitary condition cannot restrict an intersection
whose factors already include $\HH$ or $\PTO$.
It therefore does not remove the non-real-symmetric witness
$\wmat{533B|B}$ from $\HH\cap\PTO$.
Complex symmetry, or equivalently reality within $\HH$, is what
recovers $\RSym$.

\paragraph{Dimension-dependent equalities and their limits.}
For $n\leq5$, $\QQ\cap\EE=\QQ\cap\PP$ and
$\RR\cap\EE=\RR\cap\PP$; each inclusion becomes
strict at $n=6$ by \cref{prop:ER-six-separations}.
The Hermitian row has the different sharp threshold
$\HH\cap\EE=\HH\cap\PTO$ for $n\leq7$ and
$\HH\cap\PTO\subsetneq\HH\cap\EE$ for $n\geq8$,
by \cref{thm:ER-H-seven-collapse,ex:ER-H-eight}.
At $n=2$, the inclusions $\QQ\subseteq\PP$ and $\HH\subseteq\PTO$
give $\cset{3100|.}=\cset{3200|.}=\QQ$ and
$\cset{5100|.}=\cset{5300|.}=\HH$ in
\cref{fig:Euler-two-spectral-PT}.
Even at this size $\RR$ contains matrices outside $\EE$.
$(1+\mathrm i)N_2$ is the defective counterexample in
\cref{ex:defective-outside-real-witnesses}.
Conversely $\wmat{033B|B}\in\PTO$ has nonreal spectrum, so no
real-conjugation level alone implies $\RR$ or $\QQ$.
Together these examples show that $\RR$ and $\EE$ are incomparable
for every $n\geq2$. At the quasi-Hermitian and Hermitian levels,
the triangle in \cref{ex:hermitian-triangle} is in $\HH\subseteq\QQ$
but not in $\EE$ from dimension three onward. Thus $\HH\cap\EE$ and
$\HH\cap\PTO$ are proper in $\HH$ from that dimension; this is distinct
from the later threshold at which they differ from each other.
The detailed PT sectors and their Euler views are in
\cref{sec:spectral-PT-intersection-dictionary,sec:oblique-unbroken-PT,sec:Euler-ER}.

\begin{example}[An alternative Hermitian representative of $\pcode{1011|.}$]
\label{ex:junction-H-alternative}
The minimum for this sector is two. The following size-three
representative is useful when Hermiticity is additionally required.
A Hermitian comparison witness is
\begin{equation}
 \wmat[2]{503S|S}=\diag(1,2,3)+\frac{\mathrm i}{10}
 \begin{pmatrix}0&1&1\\-1&0&1\\-1&-1&0\end{pmatrix}.
\label{eq:UA-H-no-real}
\end{equation}
It is Hermitian, hence in $\UA\cap\QQ\cap\JO$.
A real conjugation intertwiner must be diagonal because its
real part is simple diagonal; the three imaginary edges force
$s_1=-s_2$, $s_1=-s_3$, $s_2=-s_3$, hence all $s_i=0$.
Thus $\wmat[2]{503S|S}\notin\EE$, and therefore not in $\PP$.

\end{example}

\paragraph{Real-spectrum collapse through dimension five.}
\label{sec:ER-intersections}
The real-witness normalization of \cref{prop:ER-normal-form} and the
negative-square Jordan criterion of \cref{prop:negative-square-converse}
provide the structural inputs. We now impose real spectrum and determine
when the negative-square blocks can be replaced by real involutions.
This gives the low-dimensional exclusion before the witnesses proving
sharpness at size six.

\begin{lemma}[Real parity for negative-square blocks of size two or four]
\label{lem:ER-negative-four-parity}
Let $m=2$ or $4$, let $J\in M_m(\R)$ satisfy $J^2=-I$, and suppose
$AJ=JA^*$ and $\spec A\subseteq\R$. Then $A$ admits a real
involution $\mathcal P$ satisfying $A\mathcal P=\mathcal PA^*$.
No diagonalizability of $A$ or symmetry of $J$ is assumed.
\end{lemma}
\begin{proof}
All changes of real coordinates preserve the assertion. For $m=2$
choose coordinates with $J=J_0$. The general allowed block is
\begin{equation}
 B=aI+bJ_0+\mathrm{i}(cZ_0+dW_0),\quad
 Z_0=\diag(1,-1),\quad W_0=\begin{pmatrix}0&1\\1&0\end{pmatrix},
 \quad a,b,c,d\in\R.
 \label{eq:ER-negative-two}
\end{equation}
Its eigenvalues are $a\pm\mathrm i\sqrt{b^2+c^2+d^2}$, so real
spectrum forces $B=aI$. Parity $I$ works.

Now let $m=4$. Since $J$ is real, the commuting antilinear map $JK$
squares to $-I$. By \cref{prop:negative-square-converse}, each real
eigenvalue has an even number of Jordan blocks of every size.
The only possibilities are two distinct real eigenvalues, each with
two size-one blocks; a scalar matrix; or two size-two blocks at
one real eigenvalue. Consequently, with
\begin{equation}
 a=\tfrac14\tr A\in\R,\quad B=A-aI=X+\mathrm iY,\quad
 B^2=cI,\quad c=\tfrac14\tr B^2\geq0,
 \label{eq:ER-four-quadratic}
\end{equation}
the real matrices $X,Y$ obey
\begin{equation}
 \begin{gathered}
 XY=-YX,\qquad Z:=X^2,\qquad Y^2=Z-cI,\\
 [Z,X]=[Z,Y]=[Z,J]=0,\\
 [X,J]=0,\qquad YJ=-JY.
 \end{gathered}
 \label{eq:ER-four-central-square}
\end{equation}
A real parity for $B$ is also one for $A$.

Take the real primary decomposition of $Z$. Every primary space is
$J$-invariant, hence has even real dimension, and is preserved by
$X,Y$. If there is more than one primary space, both have dimension
two. Each restriction has real spectrum and a negative-square
witness; the two-dimensional argument above supplies parity $I$
on each. It remains to treat a single real primary component.

If its eigenvalues form a nonreal conjugate pair, real polynomial
Hermite interpolation gives $R=f(Z)$ with $R^2=-I$: prescribe $f=\mathrm i$
on the upper-half-plane eigenvalue, $f=-\mathrm i$ on its conjugate,
and zero derivatives through the respective Jordan orders.
Then $R$ commutes with $X,Y,J$, and $\mathcal P=JR$ is real,
squares to $I$, commutes with $X$, and anticommutes with $Y$.

Otherwise $Z$ has a single real eigenvalue $\mu$; nilpotent parts
are allowed. For $\mu>0$, its real polynomial principal square root
is invertible and
\[
 \mathcal P=XZ^{-1/2}
\]
has all required properties.

For $\mu<0$, define the normalizations
\[
 U=X(-Z)^{-1/2},\qquad V=Y(cI-Z)^{-1/2}.
\]
They satisfy $U^2=V^2=-I$ and $UV=-VU$. They therefore act as
left multiplication by two quaternionic units on a real
four-dimensional space. Explicitly, for any nonzero $w$, the four
vectors $w,Uw,Vw,UVw$ are a basis: every nonzero real linear
combination of $I,U,V,UV$ is invertible. An operator commuting with
$U,V$ is right multiplication by a quaternion in this basis.
Since $Z$ commutes with both and has only the real eigenvalue $\mu$,
that quaternion must be the real scalar $\mu$. Indeed right
multiplication by $r+\bm v$ has roots $r\pm\mathrm i|\bm v|$.
Thus $Z=\mu I$, including the exclusion of a nilpotent part.
Choose right multiplication $R$ by any imaginary quaternionic unit.
It commutes with $U,V$, hence with $X,Y$, and has $R^2=-I$.
Now $\mathcal P=UR$ is the required involution.

Finally let $\mu=0$. Because $X$ commutes with $J$, it is a complex
$2\times2$ linear operator in the complex structure $J$. It is
nilpotent, so $X^2=0$ and therefore $Z=0$ exactly.
If $c>0$, let $V=Y/\sqrt c$, so $V^2=-I$ and $X$ is antilinear
in the complex structure $V$. If $X\ne0$, take $v=Xw\ne0$.
Then $Xv=0$, and $v,w$ are complex-linearly independent: otherwise
$v=zw$ would give $0=Xv=z^*v$, a contradiction. In the complex
basis $v,w$, let $K_V$ denote coefficient conjugation. Then
$X=N_2K_V$ with $N_2$ real, so $K_V$ commutes with $X$ and anticommutes with
$V$, giving a real parity. If $X=0$, any conjugation in a
$V$-complex basis works.

If $c=0$ and $X=0$, choose real Jordan chains of $Y$ and alternate
the signs along each chain; this gives a real involution
anticommuting with $Y$. If $c=0$ and $X\ne0$, instead use the
original complex structure $J$. A complex Jordan basis makes
$X=N_2$. Write $K_J$ for coefficient conjugation in this basis.
Then $Y=LK_J$ is antilinear. The equations imply
\[
 N_2L+LN_2=0,\quad LL^*=0,\qquad
 L=\begin{pmatrix}\alpha&\beta\\0&-\alpha\end{pmatrix}.
\]
The diagonal of $LL^*$ forces $\alpha=0$, so $Y=\beta N_2K_J$.
For $\beta\ne0$, coefficient conjugation multiplied by
$z=\mathrm i\beta/|\beta|$ gives $\mathcal P=zK_J$.
It squares to $I$, commutes with $N_2$, and anticommutes with
$\beta N_2K_J$, since $z\beta^*=-\beta z^*$.
For $\beta=0$ use $\mathcal P=K_J$.
The auxiliary conjugations $K_V,K_J$ act real-linearly on the
original real four-space. Each refers to its chosen complex basis.
Transforming back uses a real basis change and therefore produces
a real matrix $\mathcal P$ in the prescribed matrix coordinates.
This exhausts all cases.
\end{proof}

\begin{corollary}[Simple spectra and the collapse through five dimensions]
\label{cor:ER-real-collapse}
In every dimension, a matrix in $\EE$ with simple real spectrum
belongs to $\PP\cap\QQ$. For $n\leq5$, including defective cases,
\begin{equation}
 \boxed{\EE\cap\RR=\PP\cap\RR,\qquad
        \EE\cap\QQ=\PP\cap\QQ.}
 \label{eq:ER-low-real-collapse}
\end{equation}
\end{corollary}
\begin{proof}
At a simple real eigenvalue, $SKv=cv$ with $c\ne0$, hence
$S^2v=|c|^2v$. With a simple real spectrum these eigenvectors form
a basis, so $S^2$ has positive spectrum and the principal-root
normalization already supplies a real involution.

For $n\leq5$, the normalized negative-square part in
\cref{prop:ER-normal-form} has real dimension zero, two, or four.
\Cref{lem:ER-negative-four-parity} supplies a real parity on each
nonzero negative-square part. On the positive-square part retain
the real involution already obtained by normalization. Their direct
sum, transformed back by the real change of basis, gives PT for $A$.
The diagonalizable restriction gives the second identity.
\end{proof}
In particular $\UO\cap\RR\subseteq\PP$ through size five.
The lower bound in \cref{thm:optimal-separation} used only the
cases of sizes two and three, proved there directly.
The difference $(\EE\cap\RR)\setminus\PP$ can occur only at repeated
real eigenvalues, and is empty for $n\leq5$. The next proposition
shows that dimension six is attained in both the quasi-Hermitian and
defective sectors.

\paragraph{Sharp real-spectrum threshold at six.}
The following two witnesses distinguish the quasi-Hermitian and
defective parts of the extra real-spectrum region beyond the
collapse in \cref{cor:ER-real-collapse}.

\begin{proposition}[Six is the minimal dimension for both spectral gaps]
\label{prop:ER-six-separations}
For every $n\geq6$,
\begin{equation}
 (\EE\cap\QQ)\setminus\PP\ne\varnothing,\qquad
 (\EE\cap\RR)\setminus(\QQ\cup\PP)\ne\varnothing.
 \label{eq:ER-six-separations}
\end{equation}
In particular $(\QQ\cap\PP)\subsetneq (\QQ\cap\EE)$ and $(\RR\cap\PP)\subsetneq (\RR\cap\EE)$ for
$n\geq6$. Together with \cref{cor:ER-real-collapse}, this places
the first spectral separation at exactly dimension six, for both
the diagonalizable and defective regions.
\end{proposition}
\begin{proof}
\emph{Lower bound.}
\Cref{cor:ER-real-collapse} excludes both gaps through dimension five.

\emph{Common construction.}
For $\alpha\in\{\mathrm q,\mathrm d\}$ put
\begin{equation}
 A_{6,\alpha}=\begin{pmatrix}U_\alpha&V_\alpha\\
                         -V_\alpha^*&U_\alpha^*\end{pmatrix},\qquad
 J=\mathfrak J_3=\begin{pmatrix}0&I_3\\-I_3&0\end{pmatrix}.
 \label{eq:ER-six-block-form}
\end{equation}
We use $A_{6,\mathrm q}:=\wmat{310B|-}$ and
$A_{6,\mathrm d}:=\wmat{210B|-}$ for the two choices below.

\emph{Diagonalizable certificate.}
The first choice is
\begin{equation}
 U_{\mathrm q}=\begin{pmatrix}
 -1-\mathrm i&3\mathrm i&-\mathrm i\\
 -\mathrm i&-\mathrm i&\mathrm i\\
 0&-2+2\mathrm i&4
 \end{pmatrix},\qquad
 V_{\mathrm q}=\begin{pmatrix}
 1&3-\mathrm i&-1+3\mathrm i\\
 -1&1&-1\\
 2\mathrm i&-2&0
 \end{pmatrix}.
 \label{eq:ER-six-Q-witness}
\end{equation}
Direct multiplication and the characteristic polynomial give
\begin{equation}
 \chi_{\wmat{310B|-}}(t)=t^2(t-1)^2(t-2)^2,\qquad
 \wmat{310B|-}(\wmat{310B|-}-I)(\wmat{310B|-}-2I)=0.
 \label{eq:ER-six-Q-polynomial}
\end{equation}
The annihilating polynomial has simple real roots, so
$\wmat{310B|-}\in\QQ$, with each of $0,1,2$ of multiplicity two.

\emph{Defective certificate.}
For the defective witness take
\begin{equation}
 U_{\mathrm d}=\begin{pmatrix}
 6+2\mathrm i&-7\mathrm i&-7\\
 2&-1-2\mathrm i&-2-2\mathrm i\\
 0&0&-3
 \end{pmatrix},\qquad
 V_{\mathrm d}=\begin{pmatrix}
 0&0&3-10\mathrm i\\
 2&-1+2\mathrm i&-2-4\mathrm i\\
 -2\mathrm i&2+\mathrm i&-1+2\mathrm i
 \end{pmatrix}.
 \label{eq:ER-six-defective-witness}
\end{equation}
Here exact calculation gives
\begin{equation}
 \begin{gathered}
 \chi_{\wmat{210B|-}}(t)=t^4(t-2)^2,\qquad
 (\wmat{210B|-})^{2}(\wmat{210B|-}-2I)=0,\\
 \wmat{210B|-}(\wmat{210B|-}-2I)\ne0.
 \end{gathered}
 \label{eq:ER-six-defective-polynomial}
\end{equation}
Thus $\wmat{210B|-}\in\RR\setminus\QQ$; its minimal polynomial
is $t^2(t-2)$.

\emph{Common real-intertwiner certificate and PT exclusion.}
Both block matrices satisfy $A_{6,\alpha}J=JA_{6,\alpha}^*$ and
$J^2=-I$, establishing $\EE$ membership. To check the exclusion
of \emph{every} real involution, write
$A_{6,\alpha}=X_\alpha+\mathrm iY_\alpha$ with $X_\alpha,Y_\alpha$ real.
Solving the real linear equations gives, for each of the two choices,
\begin{equation}
 \{S:X_\alpha S=SX_\alpha,\ Y_\alpha S=-SY_\alpha\}
 =\R\mathfrak J_3.
 \label{eq:ER-six-full-witness-space}
\end{equation}
An exact certificate is the rank $35$ of the $72\times36$ integer matrix
\begin{equation}
 \mathcal L_\alpha=
 \begin{pmatrix}
 I_6\otimes X_\alpha-X_\alpha^{\mathsf T}\otimes I_6\\
 I_6\otimes Y_\alpha+Y_\alpha^{\mathsf T}\otimes I_6
 \end{pmatrix}.
 \label{eq:ER-six-linear-certificate}
\end{equation}
Exact rational row reduction gives this rank; the verified nonzero
kernel vector $\vect\mathfrak J_3$ then determines the entire kernel.
Equivalently, elimination leaves $S=b\mathfrak J_3$ with one real
free parameter. Every such $S$ has $S^2=-b^2I$, which cannot equal
$I$. Consequently both witnesses lie outside $\PP$.

\emph{Extension.}
To extend either example, adjoin distinct real scalar blocks outside
its spectrum. The disjoint spectra force off-diagonal blocks of any
conjugation intertwiner to vanish, so a real involution on the larger
matrix would restrict to one on the original block. None exists.
Diagonalizability, or the displayed defect, is preserved as appropriate.
\end{proof}

\noindent\emph{Witness positions.}
The real orthogonal negative-square coefficient gives antiunitarity;
the real-spectrum collapse through seven gives $\US$ membership.
The adjoint exclusion is proved in \eqref{eq:ER-six-adjoint-exclusion}.
For both matrices, \texttt{anc/\allowbreak witness\_code\_checks.py}
checks the polynomial identities, the rank and kernel in
\eqref{eq:ER-six-linear-certificate}, and the two trace differences
used to exclude $\mathcal J$.

The first witness occupies $(\QQ\cap\EE)\setminus (\QQ\cap\PP)$; the second occupies
$(\RR\cap\EE)\setminus((\QQ\cap\EE)\cup (\RR\cap\PP))$. The latter is a signed Euler region:
its nonemptiness does not follow just from the two strict inclusions
$(\QQ\cap\PP)\subsetneq (\QQ\cap\EE)$ and $(\RR\cap\PP)\subsetneq (\RR\cap\EE)$.
These examples concern the spectral intersections. The stronger
Hermitian gap first occurs at dimension eight
(\cref{thm:ER-H-seven-collapse,ex:ER-H-eight}), while
\cref{prop:ER-shared-six-sharp} places all six shared-adjoint gaps
at six. The latter thresholds are proved in the real-conjugation
and adjoint comparison in \cref{sec:ER-shared-regions}.

\paragraph{PT sectors and the oblique unbroken region.}
\label{sec:PT-sectors-Euler}
The general pair rules and the witnesses cited above support
a more compact reading of the two PT classes. We first collect their
spectral intersections, then distinguish the oblique set-difference
sector, and discuss their dimension-specific reductions. The six-class PT
dictionary is separate from the five-class $1,9,17$ count in
\cref{sec:five-class-reductions}. A single region in a diagram
can contain several exact codes.

\paragraph{The main sequence and the two PT classes: an intersection dictionary.}
\label{sec:spectral-PT-intersection-dictionary}
For $n\geq2$ consider the two strictly nested chains
\[
 \RSym\subsetneq\HH\subsetneq\QQ\subsetneq\RR,
 \qquad \PTO\subsetneq\PP,
\]
which give eight cross-chain pairs. At $n=1$ all six classes
coincide with the real scalars. In every size the two intersections
involving $\HH$ coincide,
and the two involving $\RSym$ both reduce to $\RSym$. Thus only
five nonautomatic intersections remain. Their inclusive codes and tests are:
\begin{center}\small
\begin{tabularx}{\linewidth}{@{}ll>{\raggedright\arraybackslash}X@{}}
\toprule Inclusive code & Intersection & Exact membership condition\\\midrule
$\loc{3200|.}$ & $\QQ\cap\PP$ & $\mathsf P\land\mathsf L\land\mathsf D$\\
$\loc{1200|.}$ & $\RR\cap\PP$ & $\mathsf P\land\mathsf L$\\
$\loc{3300|.}$ & $\QQ\cap\PTO$ & $\mathsf P_{\mathrm O}\land\mathsf L\land\mathsf D$\\
$\loc{1300|.}$ & $\RR\cap\PTO$ & $\mathsf P_{\mathrm O}\land\mathsf L$\\
$\loc{5300|.}$ & $\HH\cap\PP=\HH\cap\PTO$
& $A^\dagger=A$ and $\mathsf P_{\mathrm O}$\\\bottomrule
\end{tabularx}
\end{center}
Here $\mathsf P,\mathsf L,\mathsf D$ are
\eqref{eq:eight-predicates}, and $\mathsf P_{\mathrm O}$ is the
orthogonal-projector condition \eqref{eq:PT-orthogonal-projector}.
The real characteristic polynomial needed by $\mathsf L$ already follows
from either PT predicate. The two remaining cross-chain pairs are
\begin{equation}
 \RSym\cap\PP=\RSym\cap\PTO=\RSym.
 \label{eq:spectral-PT-real-symmetric-overlaps}
\end{equation}
In particular $\QQ\cap\PP$ and $\QQ\cap\PTO$ are respectively unbroken PT and
unbroken orthogonal-parity PT. The real-spectrum sectors $(\RR\cap\PP),(\RR\cap\PTO)$
also include defective matrices.

The four main-sequence/PT intersections form a strict diamond for
$n\geq2$:
\begin{equation}
 \begin{gathered}
 \QQ\cap\PTO=(\QQ\cap\PP)\cap(\RR\cap\PTO),\\
 \QQ\cap\PTO\subsetneq\QQ\cap\PP\subsetneq\RR\cap\PP,\\
 \QQ\cap\PTO\subsetneq\RR\cap\PTO\subsetneq\RR\cap\PP.
 \end{gathered}
 \label{eq:spectral-PT-intersection-diamond}
\end{equation}
The middle sets are incomparable. The matrix $\wmat{323S|S}$ in
\eqref{eq:PT-versus-orthogonal-witness} belongs to $(\QQ\cap\PP)\setminus (\RR\cap\PTO)$,
whereas $\wmat{233B|B}$ in \eqref{eq:intersections-two-families} belongs to
$(\RR\cap\PTO)\setminus (\QQ\cap\PP)$. These also prove the strict inclusions in the
diamond. As elsewhere, extensions by distinct disjoint real scalar
blocks preserve the exclusions in higher dimensions.

The Hermitian and real-symmetric regions sit strictly inside the
diamond's common intersection:
\begin{equation}
 \RSym\subsetneq (\HH\cap\PTO)\subsetneq (\QQ\cap\PTO).
 \label{eq:spectral-PT-Hermitian-core}
\end{equation}
For the first strictness, $\sigma_y$ is Hermitian and has the real
orthogonal parity $\sigma_z$, but is not real symmetric. For the
second, $\wmat{433B|B}$ is real and diagonalizable with real eigenvalues,
so is in $\QQ\cap\PTO$, but is not Hermitian. Again disjoint real scalar
extensions give witnesses for $n>2$.

Every higher intersection of these six classes reduces to this
dictionary or an original class: keep only the smallest member
selected from each chain; if $\HH$ remains, use
$\HH\cap\PP=\HH\cap\PTO$; if $\RSym$ remains, the result is
$\RSym$. For example
\[
 \QQ\cap\RR\cap\PP\cap\PTO=(\QQ\cap\PTO),\qquad
 \HH\cap\QQ\cap\PP\cap\PTO=(\HH\cap\PTO).
\]
These selectors specify whole overlapping sets, not mutually exclusive cells
of an Euler diagram. In dimension two $\cset{3200|.}=\QQ$ and $\cset{5300|.}=\HH$;
for $n\geq3$ the Hermitian triangle in
\cref{ex:hermitian-triangle} is outside $\PP$, so these extra
identifications fail. No additional containment of $\HH$ in PT is
implied by $\HH\subseteq\QQ$.

\paragraph{The strictly oblique unbroken PT sector.}
\label{sec:oblique-unbroken-PT}
We call the part of $\QQ\cap\PP$ outside $\PTO$ the
\emph{strictly oblique unbroken PT sector} and write
\begin{equation}
 \boxed{\mathcal U_{\mathrm{obl}}
 :=\QQ\cap(\PP\setminus\PTO)
 =(\QQ\cap\PP)\setminus(\QQ\cap\PTO)
 =(\QQ\cap\PP)\setminus(\RR\cap\PTO).}
 \label{eq:oblique-unbroken-definition}
\end{equation}
The last equality uses $(\QQ\cap\PP)\subseteq\QQ\subseteq\RR$.
This is a set-difference sector, so specifying its positive
intersections alone is insufficient. It consists of real-spectrum,
diagonalizable matrices for which every real involutory PT parity
is nonorthogonal in the fixed Euclidean inner product.

The adjective ``strictly'' is essential: displaying one nonorthogonal
parity does not exclude the existence of a different orthogonal
parity for the same matrix. ``Oblique'' refers to the idempotent
$E=(I-\mathcal P)/2$. A real involution is orthogonal exactly when it
is symmetric, which is equivalent to $E=E^{\mathsf T}$. Thus every
parity projector in this sector is an oblique, rather than orthogonal,
projection. Equivalently, no admitted real parity makes
$\mathcal P K$ antiunitary in the standard inner product.

\paragraph{Exact criteria and exclusions.}
Using the predicates of the preceding dictionary,
\begin{equation}
 A\in\mathcal U_{\mathrm{obl}}
 \iff \mathsf P(A)\land\mathsf L(A)\land\mathsf D(A)
                       \land\neg\mathsf P_{\mathrm O}(A).
 \label{eq:oblique-unbroken-predicates}
\end{equation}
Here the negative condition means that the real symmetric-projector
feasibility problem \eqref{eq:PT-orthogonal-projector} has no solution;
it cannot be certified merely by finding a nonsymmetric solution of
the unconstrained parity problem. Every member has a positive metric,
because it belongs to $\QQ$. Nevertheless
\begin{equation}
 \mathcal U_{\mathrm{obl}}\cap\HH=\varnothing,
 \qquad \mathcal U_{\mathrm{obl}}\cap\CSym=\varnothing.
 \label{eq:oblique-unbroken-exclusions}
\end{equation}
Indeed, either Hermiticity or complex symmetry strengthens PT to
orthogonal-parity PT by
\cref{prop:expanded-intersection-identities}. In particular every
member is nonnormal: a normal matrix with real spectrum is Hermitian.
In dimension one the sector is empty, while in every dimension
$n\geq2$ it is nonempty, as the examples below show. It can intersect
$\JO$ and hence $\mathcal J$; no incompatibility with the adjoint branch is implied.

\paragraph{An isospectral two-level family and entry into orthogonal-parity PT.}
For $t\in\R$ set
\begin{equation}
 B(t)=\begin{pmatrix}
 \mathrm{i}&\sqrt3\,\mathrm{e}^t\\
 \sqrt3\,\mathrm{e}^{-t}&-\mathrm{i}
 \end{pmatrix},\qquad
 \mathcal P(t)=\begin{pmatrix}0&\mathrm{e}^t\\\mathrm{e}^{-t}&0\end{pmatrix}.
 \label{eq:oblique-unbroken-family}
\end{equation}
Direct multiplication gives
\begin{equation}
 B(t)^2=2I,\qquad \spec B(t)=\{-\sqrt2,\sqrt2\},\qquad
 \mathcal P(t)^2=I,\qquad B(t)\mathcal P(t)=\mathcal P(t)B(t)^*.
 \label{eq:oblique-unbroken-family-identities}
\end{equation}
Thus the spectrum is real and simple for every $t$. To rule out all
orthogonal parities, a real symmetric involution anticommuting with
$Y=\diag(1,-1)$ must be
$\left(\begin{smallmatrix}0&b\\b&0\end{smallmatrix}\right)$ with
$b=\pm1$. Commutation with the real part of $B(t)$ then requires
$\mathrm{e}^t=\mathrm{e}^{-t}$, hence $t=0$. Consequently
\begin{equation}
 B(t)\in\mathcal U_{\mathrm{obl}}\quad(t\ne0),\qquad
 B(0)\in (\QQ\cap\PTO)\cap\CSym.
 \label{eq:oblique-unbroken-family-membership}
\end{equation}
The matrix $\wmat{323S|S}$ in \eqref{eq:PT-versus-orthogonal-witness} is the
member $t=\tfrac12\log3$. For every $t$ the real orthogonal
adjoint intertwiner $O=\sigma_x$ satisfies
$B(t)O=OB(t)^\dagger$, proving
$\mathcal U_{\mathrm{obl}}\cap\JO\ne\varnothing$.
An explicit positive metric is
\begin{equation}
 \eta_t=\begin{pmatrix}
 \mathrm{e}^{-t}&-\mathrm{i}/\sqrt3\\
 \mathrm{i}/\sqrt3&\mathrm{e}^t
 \end{pmatrix}>0,\qquad
 B(t)^\dagger\eta_t=\eta_tB(t),\qquad \det\eta_t=\frac23.
 \label{eq:oblique-unbroken-positive-metric}
\end{equation}
The entry from $\mathcal U_{\mathrm{obl}}$ into $\QQ\cap\PTO$ at $t=0$
requires no eigenvalue collision, exceptional point, or loss of a
complete eigenbasis. It is a change of available Euclidean symmetry.
Appending distinct real scalar blocks outside $\{\pm\sqrt2\}$ gives
examples in every $n\geq3$. Disjoint spectra force any parity
intertwiner to be block diagonal, so an orthogonal parity on the
extension would contradict the two-level exclusion.

\paragraph{Dependence on the inner product and the allowed changes of basis.}
Strict obliqueness is relative to the fixed Euclidean real structure,
not an obstruction under arbitrary real similarities. Put
\begin{equation}
 R_t=\diag(\mathrm{e}^{t/2},\mathrm{e}^{-t/2}),\qquad
 B(t)=R_tB(0)R_t^{-1},\quad
 \mathcal P(t)=R_t\sigma_xR_t^{-1}.
 \label{eq:oblique-unbroken-similarity}
\end{equation}
More generally any real involution is real-similar to
$\diag(I_p,-I_q)$, so a matrix in this sector can be carried into
$\QQ\cap\PTO$ by a real change of coordinates that is not required to preserve
the Euclidean inner product. Real orthogonal changes, in contrast,
preserve membership in $\mathcal U_{\mathrm{obl}}$. Positivity of
$\eta_t$ therefore coexists with the absence of Euclidean-orthogonal
parity in the original coordinates.

\paragraph{Local persistence and boundary behaviour.}
The class $\PTO$ is closed. Indeed, from any convergent sequence
$A_k\in\PTO$, choose witnessing real orthogonal involutions
$\mathcal P_k$. Their compact parameter set provides a convergent
subsequence, and passage to the limit preserves the parity equations.
Hence $\mathcal U_{\mathrm{obl}}$ is relatively open in $\QQ\cap\PP$.
This is a topological statement about exclusion of orthogonal parity.

Along \eqref{eq:oblique-unbroken-family} we have
$B(t)\to B(0)\in\QQ\cap\PTO$ as $t\to0$ through nonzero values.
Thus $\mathcal U_{\mathrm{obl}}$ is not closed. Orthogonal parity
can appear without a spectral transition. The two signs of $t$
give different arcs of this curve after removing $B(0)$.
The example alone gives no information about paths between the
arcs in the entire sector. We next compare the two parity tests
with the other branches in Pauli coordinates.

\paragraph{Two-level real and orthogonal parity: exact tests and a separating witness.}
\label{sec:two-parity-local}
In dimension two, write
\begin{equation}
 A=aI+(\bm h+\mathrm{i}\bm g)\cdot\bm\sigma,
 \qquad a\in\R,\quad\bm h,\bm g\in\R^3,
 \qquad\bm h\cdot\bm g=0.
 \label{eq:intersections-two-Pauli}
\end{equation}
This describes $\CC=\GG=\mathcal J$ in dimension two; the $y$ direction refers to the standard
purely imaginary Pauli matrix $\sigma_y$ in the fixed coordinate basis.

For $n=1$ the four transpose classes contain every scalar and the
other seventeen classes consist of real scalars.
For $n=2$, use the equalities
$\mathcal J=\GG=\CC$ and $\QQ\subseteq\PP$, but the latter inclusion
does not strengthen to $\QQ\subseteq\PTO$.
In particular $\cset{0310|.}=\PTO$ and $\cset{5300|.}=\HH$ in dimension two.
In the Pauli coordinates \eqref{eq:intersections-two-Pauli},
the complete orthogonal-parity test is
\begin{equation}
 \boxed{A\in\PTO\iff
 g_y=0\quad\hbox{or}\quad(h_y=0,\ g_x=g_z=0),\qquad A\in\CC.}
 \label{eq:PT-orthogonal-two-test}
\end{equation}
To prove it, $\mathcal P=\pm I$ gives exactly the real-entry case
on the right. Otherwise
$\mathcal P=n_x\sigma_x+n_z\sigma_z$ is a reflection.
Commutation with
$X-aI=h_x\sigma_x+h_z\sigma_z+g_yJ_0$ forces $g_y=0$ and
$\bm n$ parallel to $(h_x,h_z)$ when that vector is nonzero.
Anticommutation with
$Y=g_x\sigma_x+g_z\sigma_z-h_yJ_0$ requires
$n_xg_x+n_zg_z=0$. A real characteristic polynomial supplies
$(h_x,h_z)\cdot(g_x,g_z)=0$ when $g_y=0$, so such a reflection
exists, including when the first vector vanishes.

The small matrix
\begin{equation}
 \wmat{323S|S}=\begin{pmatrix}\mathrm{i}&3\\1&-\mathrm{i}\end{pmatrix},
 \qquad (\wmat{323S|S})^2=2I,\qquad
 \mathcal P=\frac1{\sqrt3}\begin{pmatrix}0&3\\1&0\end{pmatrix}
 \label{eq:PT-versus-orthogonal-witness}
\end{equation}
is in $\QQ\cap\PP\cap\JS$. The displayed parity implements PT,
and the symmetric orthogonal $\sigma_x$ implements the adjoint
relation. The matrix lies outside $\PTO$.
Indeed its real part has only $uI+vX$ in its commutant; anticommutation
with $Y=\diag(1,-1)$ forces $u=0$, and no nonzero $vX$ is symmetric.
Thus the orthogonal restriction remains strict even inside the
unbroken PT and real orthogonal adjoint intersection. Extensions by
disjoint real scalar blocks preserve this distinction in every $n\geq2$.

\paragraph{The two-level real-parity test.}
\Cref{lem:two-nesting-inclusions} already proves $\QQ\subseteq\PP$
at size two and the exact real-parity criterion
\eqref{eq:eight-two-P-test}. That criterion supplies the parity test
for the local intersections here; the orthogonal-parity test remains
\eqref{eq:PT-orthogonal-two-test}.

\paragraph{Local witness key.}
The following witnesses certify the indicated intersections and
exclusions. Their base sizes and definition links are explicit; scalar
extensions follow \cref{sec:witness-extension-rule}.
\begin{center}\small
\begin{tabularx}{\linewidth}{@{}Xcl@{}}
\toprule Signed region & \shortstack{Witness\\size} & Witness and verification\\\midrule
$\QQ\cap\PTO$ & 2 & $\wmat{433B|B}$, \cref{sec:two-adjoint-local}\\
$(\RR\setminus\QQ)\cap\PTO$ & 2 & $\wmat{233B|B}$, \cref{sec:two-adjoint-local}\\
$(\QQ\cap\PP)\setminus\PTO$ & 2 & $\wmat{323S|S}$, \eqref{eq:PT-versus-orthogonal-witness}\\
$\RR\setminus\EE$ & 2 & $\wmat{201S|B}=B_3$, \cref{tab:optimal-separators}\\
$\HH\setminus\EE$ & 3 & $\wmat{503S|S}$, \cref{ex:hermitian-triangle}\\
\bottomrule
\end{tabularx}
\end{center}

\subsubsection{All main-sequence and real-conjugation positions}
\label{sec:gi-re-full}
The distinction between $\Nzero$ and $\QQ$ depends on the location
of the defective eigenvalue. The distinction between $\QQ$ and
$\QD$ changes one of the parity thresholds.

\begin{proposition}[A diagonal positive metric raises the parity threshold]
\label{prop:gi-re-full}
For $n\leq7$,
\[
 \QD\cap\EE=\QD\cap\PP .
\]
From size eight the difference already meets $\QD\setminus\HH$.
In total there are $1,16,19,22,24$ attainable pairs $(s,e)$ in
$\GG$ at $n=1,2,3\text{--}5,6\text{--}7,\geq8$, respectively.
\end{proposition}
\begin{table}[!htbp]\centering\small
\caption{Exact $(s,e)$ inside $\GG$. Brackets give the minimum
size and dashes mark impossible pairs. Positive intersections use
all rows and columns at least as deep as the selected tests.}
\label{tab:gi-re-full}
\renewcommand{\arraystretch}{1.45}
\begin{tabular*}{.9\linewidth}{@{\extracolsep{\fill}}ccccc@{}}
\toprule
$s\backslash e$ & $0$ & $1$ & $2$ & $3$\\\midrule
$0$ & $\wcode{003S|S}\,[2]$ & $\wcode{013B|B}\,[2]$ & $\wcode{023S|S}\,[2]$ & $\wcode{033B|B}\,[2]$\\
$1$ & $\wcode{101S|B}\,[2]$ & $\wcode{110B|-}\,[6]$ & $\wcode{123S|S}\,[2]$ & $\wcode{133B|B}\,[2]$\\
$2$ & $\wcode{201S|B}\,[2]$ & $\wcode{210B|-}\,[6]$ & $\wcode{223S|S}\,[2]$ & $\wcode{233B|B}\,[2]$\\
$3$ & $\wcode{3000|3}\,[3]$ & $\wcode{310B|-}\,[6]$ & $\wcode{323S|S}\,[2]$ & $\wcode{333B|B}\,[2]$\\
$4$ & $\wcode{4000|-}\,[3]$ & $\wcode{410B|-}\,[8]$ & $\wcode{421S|S}\,[2]$ & $\wcode{433B|B}\,[2]$\\
$5$ & $\wcode{503S|S}\,[3]$ & $\wcode{513B|B}\,[8]$ & -- & $\wcode{533B|B}\,[2]$\\
$6$ & -- & -- & -- & $\wcode{633B|3}\,[1]$\\
\bottomrule
\end{tabular*}
\end{table}
\FloatBarrier
\begin{proof}
\emph{Lower bounds and exclusions.}
Real symmetric matrices have parity $I$. Hermitian matrices admit
orthogonal parity whenever they admit real involutory parity, by
\cref{lem:polar-parity}. At size one all of $\GG$ is real, and
at two $\QQ\subseteq\PP$ by \cref{lem:two-nesting-inclusions}.
For $1\leq s\leq3$ the case $e=1$ requires size six by
\cref{cor:ER-real-collapse}. For $s=4,5$ write $A=D^{-1}HD$
with $D>0$ diagonal and $H$ Hermitian. Conjugation by $D$
takes real intertwiners for $A$ to those for $H$ and preserves
involutivity. Thus $e=1$ for $A$ forces $e=1$ for $H$,
requiring size eight by \cref{thm:ER-H-seven-collapse}.
Orthogonality need not survive this change of basis.

\emph{Witnesses through size three.}
For $e=0$ take $B_7,B_3,T,B_{10}$ for $s=0,2,4,5$,
respectively. The matrices $B_i$ are from
\cref{tab:optimal-separators}, and the
\hyperref[ex:aux-T]{triangle $T$} is given in
\eqref{eq:hierarchy-diagonal-triangle}.
For $s=3$ use \eqref{eq:symmetric-Q-outside-PT-three}, whose
nonreal diagonal excludes $\QD$. For $e=2$ the three matrices for
$s=0,2,3$ are
\[
 \begin{pmatrix}2\mathrm i&3\\1&-2\mathrm i\end{pmatrix},\qquad
 \begin{pmatrix}3\mathrm i&9\\1&-3\mathrm i\end{pmatrix},\qquad
 \begin{pmatrix}\mathrm i&3\\1&-\mathrm i\end{pmatrix}.
\]
Their squares are $-I_2,0,2I_2$, respectively. For an upper
entry $b$, the real part divided by $\sqrt b$ is a parity.
An orthogonal conjugation witness would have to exchange the
two axes, and an orthogonal transpose witness would have to
preserve each axis. Both are impossible since $b\ne1$.
The exchange $F$ implements the adjoint. For $e=2$ and $s=4$
use $B_6$. For $e=3$ take $J_0,N_2$, the
\hyperref[ex:aux-triangular]{triangular matrix $\wmat{333B|B}$},
$B_5$ and $[1]$ for $s=0,2,3,5,6$, respectively, and
$\wmat{433B|B}$ from \cref{cor:diamond-V-positive} for $s=4$.
In every column adding $I$ to the $s=2$ witness gives the
$s=1$ witness. Only the location of the double Jordan block
matters for this change of depth.

\emph{Real invertibility without involutory parity.}
For $s=0$ take $J_0+\mathrm iZ$ from \cref{ex:negative-square}.
The two matrices in \cref{prop:ER-six-separations} give $s=2,3$,
respectively, in the order $\wmat{210B|-},\wmat{310B|-}$.
The former has minimal polynomial $t^2(t-2)$, and the latter
has a nonreal diagonal entry. The Hermitian witness for $s=5$
is \cref{ex:ER-H-eight}.

For $s=4$ take that same Hermitian matrix $H$ at $\epsilon=1$ and put
\begin{equation}
 D=\diag(2I_2,I_6),\qquad A=\wmat{410B|-}=D^{-1}HD .
 \label{eq:gi-re-diagonal}
\end{equation}
The metric is $D^2$. The off-diagonal blocks incident with the
first two coordinates acquire unequal scale factors, excluding
Hermiticity. The similarity argument preserves $e=1$.

To verify the remaining digits write $\Theta=(I_4\otimes J_0)K$.
It commutes with $H,D$ and squares to $-I$, so $A\in\UO$.
For every spectral projection $P_\lambda$ of $H$,
$P_\lambda e_1$ and $P_\lambda e_2$ are orthogonal, since the
second equals $-\Theta P_\lambda e_1$ and
$\langle x,\Theta x\rangle=0$. Normalize the nonzero projections
and complete them to an orthonormal basis in each eigenspace.
Both $e_1$ and $e_2$ have real coordinates in the resulting basis.
Thus $D=I+e_1e_1^\dagger+e_2e_2^\dagger$ and $H$ are real in
that basis, giving $A\in\US$ as well.

Finally write $H=\left(\begin{smallmatrix}I_2&R\\R^\dagger&B\end{smallmatrix}\right)$
and $N=I_6-B$. From \eqref{eq:ER-H-eight-blocks},
$RR^\dagger=3I_2$, $RNR^\dagger=-6I_2$ and $RN^2R^\dagger=22I_2$.
Consequently
\[
 C=AA^\dagger-A^\dagger A
 =\begin{pmatrix}
 -45I_2/4 & 3RN/2\\
 3NR^\dagger/2 & 15R^\dagger R/4
 \end{pmatrix}.
\]
The diagonal cubes cancel under the trace. The other terms give
\[
 \tr C^3
 =\frac{405}{16}\tr\bigl((RNR^\dagger)^2-3RN^2R^\dagger\bigr)
 =-\frac{6075}{4}.
\]
This excludes both $\mathcal J$ and $\VT$, since their witnesses
would send $C$ to $-C$ or $-C^{\mathsf T}$ up to similarity.
All the stated positions persist by separated real scalar extension.
\end{proof}

\subsection{Main sequence and adjoint symmetry \texorpdfstring{$(s,j)$}{(s,j)}}
\label{sec:branch-pair-R-J}
The $(s,j)$ grid combines the same spectral tests with
$\mathsf J$ for $\mathcal J$, $\mathsf O$ for $\JO$, and the
real symmetric solution space of \cref{tab:matched-tests} for $\JS$.
For example, the $\QQ$ row imposes $\mathsf L\land\mathsf D$
in addition to the chosen adjoint test. Every Hermitian matrix
satisfies all three. \Cref{tab:gi-rj-full} separates the exact depths.
\begin{center}\small
\renewcommand{\arraystretch}{1.28}
\begin{tabular*}{.85\linewidth}{@{\extracolsep{\fill}}lcccc@{}}
\toprule
$\cap$ & $\mathcal J$ & $\JO$ & $\JS$ & $\HH$\\\midrule
$\RR$ & $\loc{1010|.}$ & $\loc{1020|.}$ & $\loc{1030|.}$ & $\HH$\\
$\Nzero$ & $\loc{2010|.}$ & $\loc{2020|.}$ & $\loc{2030|.}$ & $\HH$\\
$\QQ$ & $\loc{3010|.}$ & $\loc{3020|.}$ & $\loc{3030|.}$ & $\HH$\\
$\QD$ & $\loc{4010|.}$ & $\loc{4020|.}$ & $\loc{4030|.}$ & $\HH$\\
$\HH$ & $\HH$ & $\HH$ & $\HH$ & $\HH$\\
$\RSym$ & $\RSym$ & $\RSym$ & $\RSym$ & $\RSym$\\
\bottomrule
\end{tabular*}
\end{center}

\FloatBarrier
\Needspace{31\baselineskip}
\paragraph{Euler projection for $n\geq3$.}
\Cref{fig:Euler-spectral-adjoint} compares $\RR,\QQ$ with
$\mathcal J,\JO$ and marks the common Hermitian class.
It leaves $\Nzero,\QD,\JS$ unresolved and groups $\RSym$
with the rest of $\HH$. The four labelled intersections are
the entries in the $\RR,\QQ$ rows and $\mathcal J,\JO$ columns
of the grid.
\begin{figure}[htbp]
\centering
\begin{tikzpicture}[x=.98cm,y=.98cm,every node/.style={text=black}]
\useasboundingbox (1,0) rectangle (15,8);
\draw[black!30,rounded corners=4pt,line width=.45pt] (1,0) rectangle (15,8);
\node[font=\large,anchor=west] at (1.8,7.3) {$\GG$};
\path[draw=eulerR,fill=eulerR,fill opacity=.055,line width=.85pt] (6,4) circle (3);
\path[draw=eulerPT,fill=eulerPT,fill opacity=.055,line width=.85pt] (8,4) circle (3);
\path[draw=eulerR,fill=eulerR,fill opacity=.035,line width=.8pt,dashed] (6,4) circle (2.3);
\path[draw=eulerPTO!65!eulerER,fill=eulerPTO!65!eulerER,fill opacity=.035,line width=.8pt,dashed] (8,4) circle (2.3);
\path[draw=eulerH,fill=eulerH,fill opacity=.09,line width=.85pt] (7,4) circle (0.85);
\node[font=\large] at (7,4) {$\HH$};
\node[font=\large] at (3.35,4) {$\RR$};
\node[font=\large] at (10.65,4) {$\mathcal J$};
\node[font=\large] at (4.4,4) {$\QQ$};
\node[font=\large] at (9.6,4) {$\JO$};
\node[anchor=north west,align=left,text width=3.1cm,font=\small,fill=white,inner sep=5pt] at (11.3,6) {$\loc{1010|.}=\RR\cap\mathcal J$\\[3pt]
$\loc{1020|.}=\RR\cap\JO$\\[3pt]
$\loc{3010|.}=\QQ\cap\mathcal J$\\[3pt]
$\loc{3020|.}=\QQ\cap\JO$};
\end{tikzpicture}
\caption{Main sequence and adjoint branch for $n\geq3$.
Here $\cset{3010|.}=\QQ\cap\mathcal J$, $\cset{1010|.}=\RR\cap\mathcal J$,
$\cset{3020|.}=\QQ\cap\JO$, and $\cset{1020|.}=\RR\cap\JO$.
The common overlap obeys $\cset{3020|.}=(\QQ\cap\mathcal J)\cap (\RR\cap\JO)$, with
$\HH\subsetneq (\QQ\cap\JO)\subsetneq (\QQ\cap\mathcal J)\subsetneq (\RR\cap\mathcal J)$ and
$(\QQ\cap\JO)\subsetneq (\RR\cap\JO)\subsetneq (\RR\cap\mathcal J)$.
The four plain codes select whole intersections, not disjoint cells.
The local two- and three-level witness proofs follow in
\cref{sec:two-adjoint-local,sec:three-adjoint-local}.}
\label{fig:Euler-spectral-adjoint}
\end{figure}
\FloatBarrier

\Needspace{27\baselineskip}
\emph{Reduction at $n=2$.}
In \cref{fig:Euler-two-spectral-adjoint} the $\mathcal J$ contour
becomes the frame $\GG$. The $\JO$ test still separates matrices
in both $\QQ$ and $\RR\setminus\QQ$.
\begin{figure}[htbp]
\centering
\begin{tikzpicture}[x=.98cm,y=.98cm,every node/.style={text=black}]
\useasboundingbox (1,0) rectangle (15,8);
\draw[black!30,rounded corners=4pt,line width=.45pt] (1,0) rectangle (15,8);
\node[font=\large,anchor=west] at (1.8,7.3) {$\GG=\mathcal J=\CC$};
\path[draw=eulerR,fill=eulerR,fill opacity=.055,line width=.85pt] (6,4) circle (3);
\path[draw=eulerPTO!65!eulerER,fill=eulerPTO!65!eulerER,fill opacity=.055,line width=.85pt] (8,4) circle (3);
\path[draw=eulerR,fill=eulerR,fill opacity=.035,line width=.8pt,dashed] (6,4) circle (2.3);
\path[draw=eulerH,fill=eulerH,fill opacity=.09,line width=.85pt] (7,4) circle (0.85);
\node[font=\large] at (7,4) {$\HH$};
\node[font=\large] at (3.35,4) {$\RR$};
\node[font=\large] at (4.4,4) {$\QQ$};
\node[font=\large] at (10.1,4) {$\JO$};
\node[anchor=north west,align=left,text width=3.1cm,font=\small,fill=white,inner sep=5pt] at (11.3,6) {$\loc{1010|.}=\RR$\\[3pt]
$\loc{3010|.}=\QQ$\\[3pt]
$\loc{1020|.}=\RR\cap\JO$\\[3pt]
$\loc{3020|.}=\QQ\cap\JO$};
\end{tikzpicture}
\caption{Main sequence and adjoint branch for $n=2$, simplifying
\cref{fig:Euler-spectral-adjoint}. The outer class $\mathcal J$ is now the
whole frame, so $\cset{3010|.}=\QQ$ and $\cset{1010|.}=\RR$.
The remaining overlaps are $\cset{3020|.}=\QQ\cap\JO$ and
$\cset{1020|.}=\RR\cap\JO$, with $\HH\subsetneq (\QQ\cap\JO)\subsetneq (\RR\cap\JO)$.
Neither $\QQ$ nor $\RR$ is contained in $\JO$, and $\JO$ has
nonreal-spectrum members. The further relation $(\RR\cap\JO)\subseteq\PP$
is not visible when the PT classes are omitted.}
\label{fig:Euler-two-spectral-adjoint}
\end{figure}
\FloatBarrier

\paragraph{The spectral refinement and the real-orthogonal refinement.}
For $n\geq2$,
\[
\begin{gathered}
\HH\subsetneq \cset{3020|.}\subsetneq \cset{3010|.}\subsetneq \cset{1010|.},\\
\cset{3020|.}\subsetneq \cset{1020|.}\subsetneq \cset{1010|.},\\
\cset{3020|.}=\cset{3010|.}\cap \cset{1020|.}.
\end{gathered}
\]
Here $\wmat{433B|B}$ witnesses $(\QQ\cap\JO)\setminus\HH$;
$\wmat{331B|S}$ witnesses $(\QQ\cap\mathcal J)\setminus (\RR\cap\JO)$; and $\wmat{233B|B}$ witnesses
$(\RR\cap\JO)\setminus (\QQ\cap\mathcal J)$. These certificates also establish every
strict inclusion displayed. The $\QQ$ cells are exactly the
diagonalizable parts of their $\RR$ cells; in particular,
\begin{equation}
 \QQ\cap\JO=\RR\cap\JO\cap\{A:A\text{ is diagonalizable}\}.
 \label{eq:JO-real-intersection}
\end{equation}
This last condition cannot be dropped: the nilpotent matrix
$N=\left(\begin{smallmatrix}0&1\\0&0\end{smallmatrix}\right)$ has
$N\sigma_x=\sigma_xN^\dagger$, so $N\in(\RR\cap\JO)\setminus\QQ$.
The witness $I$ puts every Hermitian matrix in
$\JS\subseteq\JO\subseteq\mathcal J$. Thus every entry in the
$\HH$ row equals $\HH$. The $\HH$ column also equals $\HH$
down to that row. Its final entry is $\RSym$, a proper subclass
of $\HH$ for $n\geq2$.

\paragraph{Low dimensions and separating the top classes.}
At $n=2$, $\mathcal J=\GG$ gives $\cset{3010|.}=\QQ$ and
$\cset{1010|.}=\RR$ in \cref{fig:Euler-two-spectral-adjoint}.
The real orthogonal test still changes both intersections.
More explicitly, $B$ from \eqref{eq:JO-excluded-real-spectrum}
has $B^2=I$ and lies in $\QQ\setminus\JO$, whereas
$\wmat{013B|B}\in\JO$ has square $-2I$ and hence nonreal
spectrum. Thus $\JO$ is incomparable with both $\QQ$ and $\RR$
for every $n\geq2$, using disjoint real scalar extensions.
From dimension three, $\wmat{330B|-}\in\QQ\setminus\mathcal J$
shows that these equalities fail. The real $\wmat{033B|B}$ belongs to
$\JO$ but has nonreal spectrum. Thus neither adjoint level
forces real spectrum; conversely real spectrum does not force
either adjoint level in the dimensions specified above.
In particular the four intersections of $\RR,\QQ$ with
$\mathcal J,\JO$ are distinct at three. The extensions of
$\wmat{331B|S}$ and $\wmat{233B|B}$ separate the two middle
sets $\QQ\cap\mathcal J$ and $\RR\cap\JO$ in opposite directions.
The explicit two- and three-level tests follow below. The
comparison with $\UA$ appears in \cref{fig:Euler-junction-H-common}(a).

\paragraph{The antiunitary refinement of \texorpdfstring{$\QQ\cap\JO$}{Q intersect J\_O}.}
\label{sec:RJ-antiunitary-refinement}
For $n\leq3$, \cref{prop:UA-position} gives
$\JO\subseteq\US=\UA$, so
\[
 \QQ\cap\JO\cap\US=\QQ\cap\JO\cap\UA=\QQ\cap\JO.
\]
For every $n\geq4$, however,
\[
 \QQ\cap\JO\cap\UA\subsetneq\QQ\cap\JO.
\]
Indeed, $\wmat{3030|-}$ from \eqref{eq:UA-J-separation-four}
belongs to $(\QQ\cap\JO)\setminus\UA$.
Its metric, Gershgorin, and phase-cycle certificates are given
in \cref{lem:junction-pairs-size-four}; disjoint real scalar
extensions preserve the memberships and exclusion.
Thus the pair-only sector $(\QQ\cap\JO)\setminus\UA$ has sharp
onset four. By contrast, its non-Hermitian triple overlap is already
nonempty in dimension two by \cref{prop:hierarchy-H-common-gap}.

\paragraph{Two-level adjoint intersections and canonical witness families.}
\label{sec:two-adjoint-local}
For $2\times2$ matrices, $\mathcal J=\GG=\CC$, and every
quasi-Hermitian matrix has real involutory parity. A direct
justification is given in \eqref{eq:eight-two-P-test}. Hence
\begin{equation}
 \boxed{\mathcal J\cap\RR=\RR,\qquad
 \mathcal J\cap\QQ=\QQ,\qquad \PP\cap\QQ=\QQ.}
 \label{eq:intersections-two-J-P}
\end{equation}
The restriction to $\JO$ is substantial even within $\QQ$.
Use the Pauli coordinates \eqref{eq:intersections-two-Pauli}.
The exact additional real-orthogonal condition is
\begin{equation}
 \boxed{A\in\JO\iff
 \bm g=0\quad\text{or}\quad h_y=0\quad\text{or}\quad
 (h_x=h_z=0\ \text{and}\ g_y=0).}
 \label{eq:intersections-two-JO-Pauli}
\end{equation}
Indeed, $O=\pm I$ gives the Hermitian case. A real orthogonal
reflection is $O=n_x\sigma_x+n_z\sigma_z$, $n_x^2+n_z^2=1$;
its metric equation requires $\bm h$ parallel to $\bm n$ and
$\bm g\perp\bm n$. This is exactly the $h_y=0$ case, with
$\bm n$ chosen perpendicular to $\bm g$ if $\bm h=0$.
A nonsymmetric rotation either forces Hermiticity or is the
quarter-turn $\pm J_0$; the latter requires $\bm h$ parallel to
the $y$ axis and $g_y=0$, by the algebraic fixed-space calculation in
\cref{sec:JO-fixed-blocks}. These exhaust $O(2,\R)$.

Put $\delta=|\bm h|^2-|\bm g|^2$. The full intersections are
obtained by adding $\delta\geq0$ for $\RR$, or
$\delta>0$ or $\bm h=\bm g=0$ for $\QQ$, to
\eqref{eq:intersections-two-JO-Pauli}. Equivalently, for any
matrix already known to be in one of the three classes $\PP,\mathcal J,\JO$, set
$B=A-(\tr A/2)I$ and $\delta=\tr B^2/2$. Then
\begin{equation}
 A\in\RR\iff\delta\geq0,\qquad
 A\in\QQ\iff\delta>0\ \text{or}\ B=0.
 \label{eq:intersections-two-spectral-test}
\end{equation}

There is a further inclusion special to dimension two:
\begin{equation}
 \boxed{\RR\cap\JO\subseteq\PP.}
 \label{eq:intersections-two-JO-in-P}
\end{equation}
The proof of \cref{thm:optimal-separation} used the restriction to
$\JS$, where the adjoint witness can be taken symmetric.
Suppose $A$ is non-Hermitian and admits a reflection as its adjoint
witness. A real orthogonal change of basis puts
\eqref{eq:intersections-two-Pauli} into
$A=aI+\gamma\sigma_z+\mathrm{i}(u\sigma_x+v\sigma_y)$, with real
$\gamma,u,v$. Its entrywise parts are
$X=aI+\gamma\sigma_z+vJ_0$ and $Y=u\sigma_x$.
Reality gives $c=\gamma^2-v^2\geq u^2$. If $c>0$, the real
involution $T=(X-aI)/\sqrt c$ commutes with $X$ and anticommutes
with $Y$. If $c=0$, then $u=0$ and $A$ is real, so $T=I$ works.
In the quarter-turn case $A=aI+\mathrm{i}Y$ with $Y$ real and traceless.
Every nonzero real traceless two-by-two matrix has a real basis
$(v,Yv)$ in which its matrix is off-diagonal; a diagonal grading
then gives a real involution anticommuting with $Y$. The zero case
is immediate. Finally Hermitian matrices are in $\QQ\subseteq\PP$.

To exhibit the regions explicitly, define
\begin{equation}
 F(t)=\begin{pmatrix}0&1\\t&0\end{pmatrix},\qquad
 G(t)=\begin{pmatrix}\mathrm{i}t&3-4\mathrm{i}\\3+4\mathrm{i}&-\mathrm{i}t\end{pmatrix},\qquad t\in\R.
 \label{eq:intersections-two-families}
\end{equation}
For every $t$, $F(t)\sigma_x=\sigma_xF(t)^\dagger$ and
$F(t)$ is real. Hence it is in $\PP\cap\mathcal J\cap\JO$.
Its eigenvalues are $\pm\sqrt t$. For $t>0$, the positive metric
$\eta=\diag(t,1)$ directly verifies $F(t)\in\QQ$; at $t=0$
it is defective; for $t<0$ its eigenvalues are nonreal.

For $G(t)$ the eigenvalues are $\pm\sqrt{25-t^2}$,
the real parity is $\sigma_x$, and a Hermitian involutory metric is
\begin{equation}
  M_G=\frac15\begin{pmatrix}0&3-4\mathrm{i}\\3+4\mathrm{i}&0\end{pmatrix}.
\end{equation}
Thus $G(t)\in\PP\cap\mathcal J$ for all $t$. For $t\ne0$,
$\bm h=(3,4,0)$ and $\bm g=(0,0,t)$ fail
\eqref{eq:intersections-two-JO-Pauli}, so $G(t)\notin\JO$.
In particular $G(3)=B_9$ in \cref{tab:optimal-separators} lies in
$\QQ\cap(\mathcal J\setminus\JO)$.
The boundary matrix $\wmat{231B|S}$ is a nonzero square-zero matrix.
One last boundary example is $\wmat{201S|B}=(1+\mathrm{i})N_2$: it is in
$\mathcal J\cap\RR$, but not in $\PP$ or $\JO$.
For real parity, its entrywise parts $X=Y=N_2$ would force
$TN_2=N_2T=-TN_2$, contradicting invertibility. For a real adjoint
intertwiner $O$, the real and imaginary equations force both
$N_2O=ON_2^{\mathsf{T}}$ and $N_2O=-ON_2^{\mathsf{T}}$, hence $N_2O=0$;
no such $O$ is invertible.

\paragraph{Three-level separating witnesses and a semisimple shared point.}
\label{sec:three-adjoint-local}
The inclusion $\JO\subseteq\mathcal J$ still holds, but neither
$\QQ\subseteq\mathcal J$ nor $\QQ\subseteq\PP$ survives in general.
The following examples separate the intersections while retaining
explicit witnesses or obstructions.

The Hermitian triangle $\wmat{503S|S}$ from
\cref{ex:hermitian-triangle} belongs to $\QQ\cap\JO\cap\mathcal J$
with positive metric $\eta=I$ and adjoint intertwiner $O=I$.
The identity here is an adjoint witness, not a PT parity. The same
example already excludes even
an invertible real conjugation intertwiner, so it lies outside $\PP$.

In the opposite direction, the real family $T(e)$ from
\eqref{eq:intersections-real-triangle} belongs to $\QQ\cap\PP$
for $0<e<1/\sqrt3$, using parity $I$. Its exclusion from
$\mathcal J$, and therefore from $\JO$, was proved in
\cref{prop:JO-hierarchy}.
At $e=1/\sqrt3$, it has a triple real eigenvalue and
$(T(e)-2I)^3=0$ but $(T(e)-2I)^2\ne0$; it is then in
$(\RR\cap\PP)\setminus\QQ$ and still outside $\mathcal J$.

To see that the orthogonal restriction remains nontrivial inside
$\QQ\cap\mathcal J$, use $\wmat{331B|S}\oplus[7]$. It is in
$\QQ\cap\PP\cap\mathcal J$ but not in $\JO$. The two-level
Pauli obstruction \eqref{eq:intersections-two-JO-Pauli} persists: the disjoint spectra $\{4,-4\}$
and $\{7\}$ force every adjoint intertwiner to be block diagonal,
so an orthogonal full intertwiner would require an excluded real
orthogonal two-level one.

For the ordinary nilpotent Jordan block, put
\[
 J_3(0)=\begin{pmatrix}0&1&0\\0&0&1\\0&0&0\end{pmatrix},\qquad
 F_3=\begin{pmatrix}0&0&1\\0&1&0\\1&0&0\end{pmatrix}.
\]
Then $J_3(0)F_3=F_3J_3(0)^{\mathsf T}$ and real parity $I$
give $J_3(0)\in(\RR\setminus\QQ)\cap\JO\cap\PTO$.
This is distinct from the weighted shift $\wmat{130B|-}$ with weights $1,2$
in \eqref{eq:junction-minimal-Z3}, which lies outside $\mathcal J$.

For a repeated \emph{semisimple} point in all these intersections,
take the idempotent matrix and the two witnesses
\begin{equation}
 \wmat[2]{333B|B}=\begin{pmatrix}-1/2&\mathrm{i}/2&1\\-\mathrm{i}/2&-1/2&\mathrm{i}\\-1&\mathrm{i}&2\end{pmatrix},
 \quad M=\diag(1,1,-1),\quad \mathcal P=\diag(1,-1,1).
 \label{eq:intersections-idempotent}
\end{equation}
Writing $A=\wmat[2]{333B|B}$, we have $A^2=A$, $A^\dagger M=MA$
and $A\mathcal P=\mathcal P A^*$. Both $M$ and $\mathcal P$ are
real orthogonal involutions. The matrix is diagonalizable with
eigenvalues $0,0,1$. The explicit positive metric
\begin{equation}
 \eta_*=(I-\wmat[2]{333B|B})^\dagger(I-\wmat[2]{333B|B})+(\wmat[2]{333B|B})^\dagger \wmat[2]{333B|B}>0
 \label{eq:intersections-idempotent-positive-metric}
\end{equation}
satisfies $(\wmat[2]{333B|B})^\dagger\eta_*=\eta_*\wmat[2]{333B|B}$. Positivity follows because
the two squared norms cannot vanish simultaneously on a nonzero vector;
the metric equation follows from idempotence. Thus this is a
non-Hermitian member of $\QQ\cap\PP\cap\mathcal J\cap\JO$
at a repeated eigenvalue, unlike the defective examples.

\paragraph{An explicit three-level spectral test, including repeated roots.}
For $A$ already in $\PP$, $\mathcal J$, or $\JO$, put
\begin{equation}
 B=A-\frac{\tr A}{3}I,\quad p=\tr B^2,\quad q=\tr B^3,
 \qquad \Delta_3=\frac{p^3}{2}-3q^2.
\end{equation}
These scalar quantities are real. Then
\begin{equation}
 \boxed{A\in\RR\iff\Delta_3\geq0.}
 \label{eq:intersections-three-R-test}
\end{equation}
If $\Delta_3>0$, the roots are distinct and $A\in\QQ$.
At $\Delta_3=0$ there are exactly the following diagonalizable cases:
\begin{equation}
 \boxed{A\in\QQ\iff
 B=0\quad\text{or}\quad
 \bigl(p>0\ \text{and}\ 3pB^2-3qB-p^2I=0\bigr).}
 \label{eq:intersections-three-Q-boundary}
\end{equation}
For $p=q=0$, the characteristic polynomial of $B$ is $t^3$,
so diagonalizability forces $B=0$. Otherwise $p>0$ and the double
centered root is $r=-q/p$, while the simple root is $-2r$.
Diagonalizability is equivalent to
$(B-rI)(B+2rI)=0$; using $q^2=p^3/6$ gives the displayed
matrix identity. It can equally be checked by the scalar condition
$\|3pB^2-3qB-p^2I\|_{\mathrm F}^2=0$, which uses adjoints as well as
power traces. Ordinary power traces alone cannot distinguish the
semisimple and defective cases with identical eigenvalues.

The three questions of structural membership, spectral reality and
diagonalizability therefore require separate tests. For instance,
$\wmat[2]{333B|B}$ lies in $\QQ\cap\PTO\cap\JO$ and has a repeated
eigenvalue. In \eqref{eq:intersections-idempotent}, the adjoint
metric $M$ and the PT parity $\mathcal P$ are distinct.

\paragraph{Three-level structural certificates for the adjoint branch.}
In dimension three the predicates in \eqref{eq:eight-predicates}
remain exact. The spectral predicates have the explicit cubic tests
\eqref{eq:intersections-three-R-test}--\eqref{eq:intersections-three-Q-boundary}.
There are also complete small-dimensional structural reductions.
For $\mathsf J$, either $G=0$, or there exists a complex unit vector
$u\in\C^3$ with
\begin{equation}
 [H,uu^\dagger]=0,\qquad
 G=uu^\dagger G+Guu^\dagger.
 \label{eq:eight-three-J-vector}
\end{equation}
Indeed every nontrivial Hermitian involution, up to overall sign,
is $I-2uu^\dagger$. Equivalently, $u$ is an eigenvector of $H$,
$u^\dagger Gu=0$, and $G$ vanishes as a compressed operator
on $u^\perp$. This proves completeness even when $H$ is repeated;
it does not assume a simple Hermitian part.

For $\mathsf O$, either a real symmetric involution implements
the metric equation, or a real orthogonal change of coordinates gives
\begin{equation}
 V^{\mathsf{T}}AV=a\oplus(\alpha I_2+\mathrm{i}Y_0),\qquad
 V\in O(3,\R),\quad a,\alpha\in\R,\quad
 Y_0\in M_2(\R),\quad\tr Y_0=0.
 \label{eq:eight-three-O-canonical}
\end{equation}
The first case includes Hermitian matrices via $M=I$. Up to sign,
a nontrivial witness has the form $M=I-2rr^{\mathsf{T}}$ for a real
unit vector $r$, and the conditions are \eqref{eq:eight-three-J-vector} with
$u=r$. In the second case $O=V\diag(1,J_0)V^{\mathsf{T}}$ is a real
orthogonal witness. Completeness follows from the fixed-$O$
classification in \cref{sec:JO-fixed-blocks}: generic rotations
force Hermiticity, leaving only symmetric involutions and quarter turns.

Thus, for example, $\PP\cap\mathcal J$ consists exactly of matrices satisfying the
real parity idempotent equations and the Hermitian grading equations;
$\PP\cap\JO$ satisfies the same real parity equations together with either
real symmetric metric grading or the quarter-turn form above. The
parity similarity need not be orthogonal. Testing metric properties
after a nonunitary parity realification without transforming their
norm or involution constraints would change the original class.

\paragraph{Local witness key.}
The following witnesses certify the indicated intersections and
exclusions. Their base sizes and definition links are explicit; scalar
extensions follow \cref{sec:witness-extension-rule}.
\begin{center}\small
\begin{tabularx}{\linewidth}{@{}Xcl@{}}
\toprule Signed region & \shortstack{Witness\\size} & Witness and verification\\\midrule
$(\QQ\cap\JO)\setminus\HH$ & 2 & $\wmat{433B|B}$, \cref{prop:hierarchy-H-common-gap}\\
$(\QQ\cap\JO)\setminus\UA$ & 4 & $\wmat{3030|-}$, \cref{sec:RJ-antiunitary-refinement}\\
$(\QQ\cap\mathcal J)\setminus\JO$ & 2 & $\wmat{331B|S}$, \cref{sec:two-adjoint-local}\\
$\QQ\setminus\mathcal J$ & 3 & $\wmat{330B|-}$, \cref{sec:three-adjoint-local}\\
$\QQ\cap\JO$ at a double eigenvalue & 3 & $\wmat[2]{333B|B}$, \eqref{eq:intersections-idempotent}\\
\bottomrule
\end{tabularx}
\end{center}

\subsubsection{All main-sequence and adjoint positions}
\label{sec:gi-rj-full}
The exact table distinguishes $\Nzero,\QD$ and $\JS$ within
the regions of the two diagrams. For $X=\RR,\Nzero,\QQ,\QD$,
\[
 X\supseteq X\cap\mathcal J\supseteq X\cap\JO
 \supseteq X\cap\JS\supseteq\HH .
\]
At the last two main-sequence levels each adjoint test is automatic.
At any other level apply \cref{thm:matched-polar} with target
$A^\dagger$, using the full, real and real symmetric solution spaces
in turn.

\begin{proposition}[Exact main-sequence and adjoint positions]
\label{prop:gi-rj-full}
There are $1,17,22$ attainable pairs $(s,j)$ in $\GG$ for
$n=1,2,\geq3$, respectively. The first inclusion in the display
is strict exactly from size three, and the other three are strict
exactly from size two, for every indicated $X$.
\end{proposition}
\begin{table}[!htbp]\centering\small
\caption{Exact $(s,j)$ inside $\GG$. Brackets give the least size of a
witness. Each positive intersection takes the rows at or below its
main-sequence depth and columns at or to the right of its adjoint depth.}
\label{tab:gi-rj-full}
\renewcommand{\arraystretch}{1.45}
\begin{tabular*}{.9\linewidth}{@{\extracolsep{\fill}}ccccc@{}}
\toprule
$s\backslash j$ & $0$ & $1$ & $2$ & $3$\\\midrule
$0$ & $\wcode{030B|-}\,[3]$ & $\wcode{031B|S}\,[2]$ & $\wcode{032B|B}\,[2]$ & $\wcode{033B|B}\,[2]$\\
$1$ & $\wcode{130B|-}\,[3]$ & $\wcode{131B|S}\,[2]$ & $\wcode{132B|B}\,[2]$ & $\wcode{133B|B}\,[2]$\\
$2$ & $\wcode{230B|-}\,[3]$ & $\wcode{231B|S}\,[2]$ & $\wcode{232B|B}\,[2]$ & $\wcode{233B|B}\,[2]$\\
$3$ & $\wcode{330B|-}\,[3]$ & $\wcode{331B|S}\,[2]$ & $\wcode{332B|B}\,[2]$ & $\wcode{333B|B}\,[2]$\\
$4$ & $\wcode{430B|-}\,[3]$ & $\wcode{431B|S}\,[2]$ & $\wcode{432B|B}\,[2]$ & $\wcode{433B|B}\,[2]$\\
$5$ & -- & -- & -- & $\wcode{533B|B}\,[2]$\\
$6$ & -- & -- & -- & $\wcode{633B|3}\,[1]$\\
\bottomrule
\end{tabular*}
\end{table}
\FloatBarrier
\begin{proof}
\emph{Lower bounds.}
Every Hermitian matrix has the adjoint witness $I$.
Size one gives only real scalars in $\GG$, and at two
$\mathcal J=\GG$. This proves all exclusions and lower bounds.

\emph{The outer columns.}
For $j=0$ use the five real matrices outside $\VT$ verified
in \cref{thm:gi-rv-full}. On real matrices the transpose and
adjoint equations coincide. For $j=3$ the first five rows use
$J_0,I_2+N_2,N_2,\left(\begin{smallmatrix}1&1\\0&2\end{smallmatrix}\right)$
and $F(4)$, with $F(t)$ as in \eqref{eq:intersections-two-families}. Each real nonsymmetric matrix of size two has a real
reflection implementing transposition. Indeed a reflection in an
eigenline of the symmetric part preserves that part and reverses the
skew part. The triangular example has an unpaired entry, whereas
$F(4)$ has metric $\diag(4,1)$. The last two rows use
\eqref{eq:junction-nonreal-Hermitian-witness} and $[1]$.

\emph{Unitary adjoint symmetry without a real orthogonal witness.}
For $j=1$ take $G(6),I_2+G(5),G(5),G(3)$ from
\eqref{eq:intersections-two-families}. Their squares before the
shift are $(25-t^2)I_2$, and the nonreal diagonal excludes $\QD$.
The exchange parity and failure of $\JO$ also exclude $\VO$,
since combining the two real orthogonal witnesses would give
one for $\JO$. For $s=4$ use $\wmat{431B|S}$ from
\cref{cor:diamond-V-positive}.

\emph{Orthogonal adjoint symmetry without a symmetric unitary witness.}
For $j=2$ put
\[
 L(t)=\mathrm i\begin{pmatrix}0&2\\t&0\end{pmatrix},\qquad
 R=2^{-1/2}\begin{pmatrix}1&1\\-1&1\end{pmatrix}.
\]
The five rows in order use
\[
 L(1),\quad I_2+L(0),\quad L(0),\quad
 RL(-1)R^{\mathsf T},\quad L(-1).
\]
Here $L(t)^2=-2tI_2$. The first matrix is $B_8$ in
\cref{tab:optimal-separators}. The last matrix has metric $\diag(1,2)$,
and rotation produces nonreal diagonal entries $\pm\mathrm i/2$,
excluding $\QD$. For $t=1,0,-1$, the witnesses $Z,F,J_0$ give
orthogonal parity, transposition and the adjoint, respectively.
To exclude $\JS$ it suffices by \cref{prop:intertwiner-asymmetry}
to exclude a symmetric orthogonal adjoint witness. For a real
symmetric solution $\left(\begin{smallmatrix}p&q\\q&r\end{smallmatrix}\right)$
the equations give $q=0$ and $2r=-tp$. Since $|t|<2$ this cannot
be orthogonal. Real shifts and real orthogonal similarity preserve
these witnesses and exclusions. This proves all entries and
separated real scalar extensions preserve them at larger sizes.
\end{proof}

\subsection{Main sequence and antiunitary symmetry \texorpdfstring{$(s,u)$}{(s,u)}}
\label{sec:branch-pair-R-U}
The $(s,u)$ grid tests the union and each arm separately.
For instance, $\cset{3002|.}=\cset{300S|.}\cup\cset{300O|.}$,
whereas $\cset{3300|.}$ asks for orthogonal parity. On the
Hermitian row the distinction is particularly simple. Every
Hermitian matrix belongs to $\US$, while $\UO$ selects
$\HH\cap\EE$ by \eqref{eq:gi-rv-endpoints}.
\Cref{tab:gi-ru-full,prop:gi-rub} give the exact positions and
the further split at $e=3$.
\begin{center}\small
\renewcommand{\arraystretch}{1.28}
\begin{tabular*}{.94\linewidth}{@{\extracolsep{\fill}}lccccc@{}}
\toprule
$\cap$ & $\UA$ & $\US\cup\UO$ & $\PTO$ & $\US$ & $\UO$\\\midrule
$\RR$ & $\loc{1001|.}$ & $\loc{1002|.}$ & $\loc{1300|.}$ & $\loc{100S|.}$ & $\loc{100O|.}$\\
$\Nzero$ & $\loc{2001|.}$ & $\loc{2002|.}$ & $\loc{2300|.}$ & $\loc{200S|.}$ & $\loc{200O|.}$\\
$\QQ$ & $\loc{3001|.}$ & $\loc{3002|.}$ & $\loc{3300|.}$ & $\loc{300S|.}$ & $\loc{300O|.}$\\
$\QD$ & $\loc{4001|.}$ & $\loc{4002|.}$ & $\loc{4300|.}$ & $\loc{400S|.}$ & $\loc{400O|.}$\\
$\HH$ & $\HH$ & $\HH$ & $\loc{5300|.}$ & $\HH$ & $\loc{5100|.}$\\
$\RSym$ & $\RSym$ & $\RSym$ & $\RSym$ & $\RSym$ & $\RSym$\\
\bottomrule
\end{tabular*}
\end{center}

% Shared contour and minimum-size keys for the seven comparisons involving U or V.
\definecolor{armR}{HTML}{486C99}
\definecolor{armQ}{HTML}{264A78}
\definecolor{armH}{HTML}{4E5D6F}
\definecolor{armRSym}{HTML}{274758}
\definecolor{armER}{HTML}{5570A7}
\definecolor{armPT}{HTML}{85507C}
\definecolor{armPTO}{HTML}{735089}
\definecolor{armJ}{HTML}{4B76AC}
\definecolor{armJO}{HTML}{795196}
\definecolor{armJS}{HTML}{993C64}
\definecolor{armUA}{HTML}{614986}
\definecolor{armUS}{HTML}{AA4F16}
\definecolor{armUO}{HTML}{14756A}
\definecolor{armVT}{HTML}{AB4B33}
\definecolor{armVS}{HTML}{804478}
\definecolor{armVO}{HTML}{325FA5}
\definecolor{armCSym}{HTML}{167355}
\tikzset{
  armRline/.style={draw=armR,line width=.83pt},
  armQline/.style={draw=armQ,line width=.83pt,dash pattern=on 4pt off 1.4pt on 1pt off 1.4pt},
  armHline/.style={draw=armH,line width=.83pt},
  armRSymline/.style={draw=armRSym,line width=.83pt},
  armERline/.style={draw=armER,line width=.83pt},
  armPTline/.style={draw=armPT,line width=.83pt,dash pattern=on 4pt off 1.4pt on 1pt off 1.4pt},
  armPTOline/.style={draw=armPTO,line width=.83pt},
  armJline/.style={draw=armJ,line width=.83pt},
  armJOline/.style={draw=armJO,line width=.83pt,dash pattern=on 4pt off 1.4pt on 1pt off 1.4pt},
  armJSline/.style={draw=armJS,line width=.83pt},
  armUAline/.style={draw=armUA,line width=.83pt},
  armUSline/.style={draw=armUS,line width=.83pt},
  armUOline/.style={draw=armUO,line width=.83pt,dash pattern=on 3pt off 1.5pt},
  armVTline/.style={draw=armVT,line width=.83pt},
  armVSline/.style={draw=armVS,line width=.83pt},
  armVOline/.style={draw=armVO,line width=.83pt,dash pattern=on 3pt off 1.5pt},
  armCSymline/.style={draw=armCSym,line width=.83pt},
  minimum/.style={font=\scriptsize\boldmath,text=inkblue,inner sep=0pt},
  late/.style={fill=inkblue,text=white,rounded corners=1.7pt,inner xsep=1.15pt,inner ysep=.85pt}}
\newcommand{\armkey}[2]{\tikz[baseline=-.45ex]{\draw[arm#1line] (0,0)--(.54,0);}\,#2}

\FloatBarrier
\Needspace{44\baselineskip}
\paragraph{The main sequence and both antiunitary arms.}
\label{sec:Euler-R-U}
\Cref{fig:Euler-R-U} retains $\RR,\QQ,\HH,\RSym$ and the three
tests $\UA,\US,\UO$. A number gives the least size for the indicated
memberships and exclusions. In (c) the orange disc is
$D=\UA\setminus\US$. It misses $\RR$ through size seven.
In (d) the orange contour encloses $\US$ itself.
\begin{figure}[!htbp]\centering
{\small \armkey{R}{$\RR$}\quad
\armkey{Q}{$\QQ$}\quad
\armkey{H}{$\HH$}\quad
\armkey{RSym}{$\RSym$}\quad
\armkey{UA}{$\UA$}\quad
\armkey{US}{$\US$}\quad
\armkey{UO}{$\UO$}\par}\medskip
\begin{minipage}[t]{.49\linewidth}\centering\small
\textbf{(a)}~$n=2$\enspace\textcolor{inkblue}{$\UA=\US=\GG$}\par\smallskip
\begin{tikzpicture}[x=0.827cm,y=0.827cm]
\draw[rounded corners=4pt,draw=inkblue!55,line width=.55pt] (-4.5,-3.45) rectangle (4.5,3.45);
\path[armRline,fill=armR,fill opacity=0.066] (-1,0) circle (3);
\path[armQline,fill=armQ,fill opacity=0.038] (-1,0) circle (2.25);
\path[armUOline,fill=armUO,fill opacity=0.126] (1,-0.2) circle (2.65);
\path[armHline,fill=armH,fill opacity=0.14] (-0.44,0.8) circle (0.64);
\path[armRSymline,fill=armRSym,fill opacity=0.3] (-0.19,0.67) circle (0.25);
\node[minimum] at (3.503,2.453) {$2$};
\node[minimum] at (-3.605,0.307) {$2$};
\node[minimum] at (2.787,-0.562) {$2$};
\node[minimum] at (1.611,-0.256) {$2$};
\node[minimum] at (-2.429,0.204) {$2$};
\node[minimum] at (-0.332,-0.92) {$2$};
\node[minimum] at (-0.69,0.971) {$2$};
\node[minimum] at (-0.179,0.664) {$1$};
\EulerTag{\RR}{-3.98,1.83}{-3.71892,1.26785}
\EulerTag{\QQ}{-3.8,-2.2}{-2.77302,-1.38524}
\EulerTag{\UO}{3.74,-2.31}{3.22248,-1.64329}
\EulerTag{\HH}{-1.37,2.59}{-0.71048,1.38004}
\EulerTag{\RSym}{0.79,0.69}{0.05905,0.69179}
\end{tikzpicture}\end{minipage}\hfill
\begin{minipage}[t]{.49\linewidth}\centering\small
\textbf{(b)}~$n=3$\enspace\textcolor{inkblue}{$\UA=\US$}\par\smallskip
\begin{tikzpicture}[x=0.827cm,y=0.827cm]
\draw[rounded corners=4pt,draw=inkblue!55,line width=.55pt] (-4.5,-3.45) rectangle (4.5,3.45);
\path[armRline,fill=armR,fill opacity=0.066] (-1,0) circle (3);
\path[armQline,fill=armQ,fill opacity=0.038] (-1,0) circle (2.25);
\path[armUSline,fill=armUS,fill opacity=0.123] (1,0) circle (3);
\path[armUOline,fill=armUO,fill opacity=0.126] (1,-0.4) circle (2.15);
\path[armHline,fill=armH,fill opacity=0.14] (-0.44,0.8) circle (0.64);
\path[armRSymline,fill=armRSym,fill opacity=0.3] (-0.19,0.67) circle (0.25);
\node[minimum] at (-3.78,2.68) {$3$};
\node[minimum] at (-3.605,-0.307) {$3$};
\node[minimum] at (2.429,1.942) {$2$};
\node[minimum] at (-0.23,-2.453) {$2$};
\node[minimum] at (1.56,-0.562) {$2$};
\node[minimum] at (2.531,-0.664) {$2$};
\node[minimum] at (-2.634,0) {$3$};
\node[minimum] at (-1.509,0.358) {$2$};
\node[minimum] at (-0.077,-0.818) {$2$};
\node[minimum] at (-0.639,0.46) {$2$};
\node[minimum] at (-0.179,0.664) {$1$};
\node[minimum] at (-0.844,1.022) {$3$};
\node[minimum] at (0.435,2.198) {$2$};
\EulerTag{\RR}{-3.98,1.83}{-3.71892,1.26785}
\EulerTag{\QQ}{-3.8,-2.2}{-2.77302,-1.38524}
\EulerTag{\US}{3.94,2.06}{3.5715,1.54511}
\EulerTag{\UO}{3.74,-2.31}{2.80314,-1.57097}
\EulerTag{\HH}{-1.37,2.59}{-0.71048,1.38004}
\EulerTag{\RSym}{0.79,0.69}{0.05905,0.69179}
\end{tikzpicture}\end{minipage}\par\medskip
\begin{minipage}[t]{.49\linewidth}\centering\small
\textbf{(c)}~$4\leq n\leq 7$\enspace\textcolor{inkblue}{$\US=\UA\setminus D$}\par\smallskip
\begin{tikzpicture}[x=0.827cm,y=0.827cm]
\draw[rounded corners=4pt,draw=inkblue!55,line width=.55pt] (-4.5,-3.45) rectangle (4.5,3.45);
\path[armRline,fill=armR,fill opacity=0.066] (-1,0) circle (3);
\path[armQline,fill=armQ,fill opacity=0.038] (-1,0) circle (2.25);
\path[armUAline,fill=armUS,fill opacity=0.123] (1,0) circle (3);
\path[armUOline,fill=armUO,fill opacity=0.126] (1,-0.4) circle (2.15);
\path[armUSline,fill=white,fill opacity=0.62] (2.99,0) circle (0.72);
\path[armHline,fill=armH,fill opacity=0.14] (-0.44,0.8) circle (0.64);
\path[armRSymline,fill=armRSym,fill opacity=0.3] (-0.19,0.67) circle (0.25);
\node[minimum] at (-3.78,2.68) {$3$};
\node[minimum] at (-3.605,-0.307) {$3$};
\node[minimum] at (2.429,1.942) {$2$};
\node[minimum] at (-0.23,-2.453) {$2$};
\node[minimum] at (1.56,-0.562) {$2$};
\node[minimum] at (2.378,-1.176) {$2$};
\node[minimum] at (-2.634,0) {$3$};
\node[minimum] at (-1.509,0.358) {$2$};
\node[minimum] at (-0.077,-0.818) {$2$};
\node[minimum] at (2.685,0) {$4$};
\node[minimum] at (3.401,0.102) {$4$};
\node[minimum] at (-0.639,0.46) {$2$};
\node[minimum] at (-0.179,0.664) {$1$};
\node[minimum] at (-0.844,1.022) {$3$};
\node[minimum] at (0.435,2.198) {$2$};
\EulerTag{\RR}{-3.98,1.83}{-3.71892,1.26785}
\EulerTag{\QQ}{-3.8,-2.2}{-2.77302,-1.38524}
\EulerTag{\UA}{3.94,2.06}{3.5715,1.54511}
\EulerTag{\UO}{3.74,-2.31}{2.80314,-1.57097}
\EulerTag{D}{3.03,1.13}{2.99,0.72}
\EulerTag{\HH}{-1.37,2.59}{-0.71048,1.38004}
\EulerTag{\RSym}{0.79,0.69}{0.05905,0.69179}
\end{tikzpicture}\end{minipage}\hfill
\begin{minipage}[t]{.49\linewidth}\centering\small
\textbf{(d)}~$n\geq 8$\par\smallskip
\begin{tikzpicture}[x=0.827cm,y=0.827cm]
\draw[rounded corners=4pt,draw=inkblue!55,line width=.55pt] (-4.5,-3.45) rectangle (4.5,3.45);
\path[armRline,fill=armR,fill opacity=0.066] (-1,0) circle (3);
\path[armQline,fill=armQ,fill opacity=0.038] (-1,0) circle (2.25);
\path[armUAline,fill=armUA,fill opacity=0.055] (1,0) circle (3);
\path[armUSline,fill=armUS,fill opacity=0.123] (1,0.55) circle (2.13);
\path[armUOline,fill=armUO,fill opacity=0.126] (1,-0.55) circle (2.13);
\path[armHline,fill=armH,fill opacity=0.14] (-0.44,0.8) circle (0.64);
\path[armRSymline,fill=armRSym,fill opacity=0.3] (-0.19,0.67) circle (0.25);
\node[minimum] at (-3.78,2.68) {$3$};
\node[minimum] at (-3.605,-0.307) {$3$};
\node[minimum] at (3.554,0) {$4$};
\node[minimum] at (-0.435,-2.402) {$8$};
\node[minimum] at (1.969,-1.891) {$4$};
\node[minimum] at (0.639,-2.044) {$8$};
\node[minimum] at (-2.634,0) {$3$};
\node[minimum] at (-1.509,0) {$8$};
\node[minimum] at (-0.281,-1.687) {$8$};
\node[minimum] at (0.281,-0.511) {$2$};
\node[minimum] at (1.611,-0.256) {$2$};
\node[minimum] at (2.531,0) {$2$};
\node[minimum] at (1.969,1.891) {$2$};
\node[minimum] at (-0.588,0.409) {$2$};
\node[minimum] at (-0.741,1.073) {$3$};
\node[minimum] at (-0.179,0.664) {$1$};
\node[minimum] at (-0.179,1.738) {$2$};
\node[minimum] at (0.639,2.044) {$2$};
\node[minimum] at (-0.435,2.402) {$8$};
\EulerTag{\RR}{-3.98,1.83}{-3.71892,1.26785}
\EulerTag{\QQ}{-3.8,-2.2}{-2.77302,-1.38524}
\EulerTag{\UA}{3.94,2.06}{3.5715,1.54511}
\EulerTag{\US}{2.87,2.98}{2.25198,2.27321}
\EulerTag{\UO}{3.74,-2.31}{2.78637,-1.71008}
\EulerTag{\HH}{-1.37,2.59}{-0.71048,1.38004}
\EulerTag{\RSym}{0.79,0.69}{0.05905,0.69179}
\end{tikzpicture}\end{minipage}
\caption[The main sequence and the antiunitary arms]{The main sequence and the antiunitary arms in $\GG$.
The dashed green contour tests $\UO$ in every panel. At size eight
both $\QQ$ and $\RR\setminus\QQ$ first meet $\UA\setminus\US$.
For $\Nzero$ and $\QD$ see \cref{tab:gi-ru-full}.}
\label{fig:Euler-R-U}
\end{figure}
\FloatBarrier

\paragraph{The parent and symmetric-arm columns.}
Take the $\RR,\QQ$ rows and the $\UA,\US$ columns. The four tests are
$\mathsf L\land\mathsf U$,
$\mathsf L\land\mathsf U_{\mathrm S}$,
$\mathsf L\land\mathsf D\land\mathsf U$, and
$\mathsf L\land\mathsf D\land\mathsf U_{\mathrm S}$,
in row order. For $\mathcal X\in\{\UA,\US\}$,
\[
 \QQ\cap\mathcal X=(\RR\cap\mathcal X)
                         \cap\{\text{diagonalizable}\},\qquad
 \HH\subsetneq\QQ\cap\mathcal X
       \subsetneq\RR\cap\mathcal X\quad(n\geq2).
\]
The witnesses are again $\wmat{433B|B}$ and $\wmat{233B|B}$, which are real and hence
in $\US$. The real matrix $\wmat{033B|B}$ has eigenvalues $\pm\mathrm i$.
Thus membership in $\US$ alone implies neither spectral reality nor
a positive metric. For these two columns,
$\HH\subseteq\US\subseteq\UA$, and $\wmat{533B|B}$ separates
$\HH$ from $\RSym$. The orthogonal arm behaves differently.
From size three the Hermitian triangle $\wmat{503S|S}$ of
\cref{ex:hermitian-triangle} lies outside $\EE$, hence outside $\UO$.

\paragraph{Quasi-Hermitian antiunitary symmetry with two adjoint exclusions.}
\label{sec:RU-adjoint-exclusion}
The pair-only sector $(\QQ\cap\UA)\setminus\JO$ first occurs
in dimension two. Every scalar in $\QQ$ is real and lies in $\JO$.
At size two, $\wmat{331B|S}=G(3)$ belongs to $\QQ$ and
$\UA=\mathcal J=\GG$, but fails the orthogonal adjoint test
by \cref{sec:two-adjoint-local}. Excluding $\mathcal J$ itself
requires at least three dimensions. For this stronger exclusion take
$\wmat{330B|-}=T(1/4)$, with $T(e)$ defined in
\eqref{eq:intersections-real-triangle}.
This real matrix has the three simple real eigenvalues
$2,2\pm\sqrt{13}/4$, hence belongs to $\QQ\cap\US\subseteq\QQ\cap\UA$.
The triangle obstruction proved with
\eqref{eq:intersections-real-triangle} excludes $\mathcal J$,
and therefore also $\JO$.
It is non-Hermitian, and disjoint real scalar extensions preserve
all these memberships and exclusions.

\label{sec:UAp-intersections}
\paragraph{Dimension thresholds for antiunitary symmetry with real spectrum.}
For $n\leq2$, intersecting either $\UA$ or $\US$ with $\RR$
or $\QQ$ leaves the spectral class unchanged. In
\cref{fig:Euler-R-U}(a) both tests fill the frame.
Imposing $\UO$ as well selects $u=\bothdepth$ in
\cref{tab:gi-ru-full}. At $n=3$ the two
antiunitary tests still coincide, but $\wmat{3200|S}\in\QQ\setminus\UA$
shows that each intersection is proper in its spectral class.
Conversely the real rotation $\wmat{033B|B}\in\US$ has nonreal
spectrum. Thus each of $\UA,\US$ is incomparable with each of
$\QQ,\RR$ for $n\geq3$; the same witnesses extend by disjoint
real scalar blocks. The nonreal-spectrum witness $\wmat{013O|B}$
alone does not settle the filtered differences. The following
reduction and construction determine their sharp common onset.

\begin{lemma}[Small quaternionic blocks with real spectrum]
\label{lem:small-quaternion-real-spectrum}
If $A\in M_{2m}(\C)$ commutes with an antiunitary $\Theta$ of
square $-I$ and $\spec A\subseteq\R$, then $A\in\US$ for $m\leq3$.
Diagonalizability is not required.
\end{lemma}
\begin{proof}
We first obtain the quaternionic Schur form with real diagonal
\cite[Section~2, Theorem~1]{MerinoSergeichuk}. In the present case
a short induction suffices.
Choose a unit eigenvector $v$ for a real eigenvalue $\lambda$.
The vectors $v,\Theta v$ are orthonormal and their span is an
$A$-invariant, $\Theta$-invariant two-dimensional subspace, on which
$A=\lambda I_2$. Its orthogonal complement is $\Theta$-invariant;
the compression of $A$ there still commutes with $\Theta$ and has
real spectrum, by block triangularity. Induction yields an
orthonormal paired basis with an upper triangular $m\times m$
quaternionic matrix $T=(q_{ij})$ and real scalar diagonal entries.
This argument also applies at repeated or defective eigenvalues.

Consider the undirected graph with an edge $ij$ whenever $q_{ij}\ne0$,
where $i<j$. A diagonal quaternionic unitary change of basis makes
the entries on a spanning forest positive real: recursively choose
the unit quaternion at a new vertex to cancel the phase of its
incident tree edge. For at most three vertices, each connected
component has at most one edge outside the forest. A common unit
quaternion conjugation on that component leaves all real tree
entries fixed and rotates the remaining quaternion into a fixed
copy of $\C\subseteq\mathbb H$. (If that entry is real, no rotation
is needed.) Thus every entry of $T$ can be placed in that copy
of $\C$. In its complex representation, regrouping paired
coordinates gives $B\oplus B^{*}$. The antiunitary
$(x,y)\mapsto(y^{*},x^{*})$ is an involution commuting with this
matrix. Undoing the unitary changes of basis proves $A\in\US$.
\end{proof}

\begin{proposition}[Sharp real-spectrum antiunitary square thresholds]
\label{prop:real-spectrum-unitary-square-gap}
Both regions
\[
 (\QQ\cap\UA)\setminus\US,\qquad
 ((\RR\setminus\QQ)\cap\UA)\setminus\US
\]
are empty for $n\leq7$ and nonempty for every $n\geq8$.
In particular, the minimal dimension is eight for each region,
and $\RR\cap\UA=\RR\cap\US$ for $n\leq7$.
\end{proposition}
\begin{proof}
\emph{Lower bound.} By \cref{prop:UA-criteria}, a matrix in $\UA$
is unitarily equivalent to a direct sum of a real block and a
quaternionic-representation block of even complex size $2m$.
If the full spectrum is real, both summands have real spectrum.
For $n\leq7$, necessarily $m\leq3$. The lemma puts the second
summand in $\US$, while the real summand already lies in $\US$.
The direct sum of their commuting antiunitary involutions proves
the required equality, with no diagonalizability assumption.

\emph{Construction and positive memberships.} Put
\[
 Z=\diag(1,-1),\qquad
 J_0=\begin{pmatrix}0&1\\-1&0\end{pmatrix},\qquad
 T(t)=\begin{pmatrix}
 tI_2&I_2&\mathrm i Z&0\\
 0&2tI_2&I_2&J_0\\
 0&0&3tI_2&I_2\\
 0&0&0&4tI_2
 \end{pmatrix},\quad t\in\R.
\]
Every block satisfies $qJ_0=J_0q^{*}$, so $T(t)$ commutes with
$\Theta=(I_4\otimes J_0)K$ and belongs to $\UA$.
For $t\ne0$ its four distinct real diagonal scalars have
two-dimensional eigenspaces: back substitution in the triangular
system gives precisely two free coordinates for each eigenvalue.
Thus $T(t)\in\QQ$. For $t=0$, $T(0)^4=0$ and
$\operatorname{rank}T(0)^k=2(4-k)$ for $1\leq k\leq4$.
Indeed the $k$th block superdiagonal of $T(0)^k$ is $I_2$
and all earlier block diagonals vanish. Consequently its Jordan
form is $J_4(0)\oplus J_4(0)$ and it is defective.

\emph{Exclusion of an antiunitary involution.}
We show that no $T(t)$ belongs to $\US$. Write $E_k$ for the span
of the first $k$ coordinate pairs. When $t\ne0$, $E_k$ is the sum
of the eigenspaces for $t,2t,\ldots,kt$. When $t=0$, it is
$\ker T(0)^k$. Every antiunitary commuting with $T(t)$ therefore
preserves this flag. Since it is an isometry, it also preserves
the orthogonal differences $E_k\ominus E_{k-1}$. Accordingly it
has the form $\diag(U_1,U_2,U_3,U_4)K$, with $U_j$ unitary.
The three $I_2$ superdiagonal blocks force $U_1=U_2=U_3=U_4=:B$.
The $\mathrm i Z$ and $J_0$ entries force
\[
 ZB=-BZ,\qquad J_0B=BJ_0.
\]
These equations imply $B=cJ_0$, $|c|=1$, and hence
$BB^{*}=-I_2$. Every such antiunitary squares to $-I_8$,
so none is an involution. This proves the exclusions.
The witnesses may be named
\[
 \wmat{320O|-}:=T(1),\qquad \wmat{121O|S}:=T(0).
\]
\emph{Extension.}
Adjoining distinct real scalar eigenvalues outside the existing
spectra extends both witnesses to every $n>8$. Any commuting
antiunitary involution of an extension would restrict to one on
the original spectral summand, contradicting the proof above.
\end{proof}

\noindent\emph{Witness positions.}
Both witnesses admit real involutory parity. The first is outside $\mathcal J$,
whereas the second lies in $\mathcal J\setminus\JO$.
For the latter, an explicit unitary adjoint coefficient is
$F_4\otimes(\mathrm i\diag(1,-1)-J_0)/\sqrt2$.
Real parities and the zero-space exclusions are checked exactly in
\texttt{anc/\allowbreak witness\_code\_checks.py}.

\subsubsection{Transferring unitary witnesses between the antiunitary and transpose branches}
\label{sec:real-spectrum-transpose-transfer}
The size-eight threshold in $\QQ$ also follows from a relation between the
two diamonds. The relation concerns the entire set of coefficients,
so requiring a symmetric or a real orthogonal coefficient commutes
with the constructions below. Define
\[
 \mathcal L_*(A)=\{U\in U(n):AU=UA^*\},\qquad
 \mathcal L_{\mathsf T}(B)=\{U\in U(n):BU=UB^{\mathsf T}\}.
\]
For every fixed $n$ the following three families of sets coincide.
\begin{equation}
 \boxed{\{\mathcal L_*(A):A\in\QQ\}
       =\{\mathcal L_*(A):A\in\RR\}
       =\{\mathcal L_{\mathsf T}(B):B\in M_n(\C)\}.}
 \label{eq:coefficient-transfer}
\end{equation}
The matrices $A$ and $B$ may differ. Equality here means that each
realized set of coefficients occurs unchanged in the other two families.
The Hermitian-pair interpretation of transposition appears in
\cite[Supplement, Eqs.~(28)--(30) and Proposition~6]{WangGuoImaginarity}.
Here we keep $K$ fixed and track each individual coefficient
through both constructions.

\begin{proof}
For $\Theta=UK$, conjugation by $\Theta$ respects adjoints and
conjugates scalars. Write $B=D+\mathrm iH$ in Hermitian parts.
Then
\begin{align*}
 U\in\mathcal L_{\mathsf T}(B)
 &\iff \Theta B^\dagger\Theta^{-1}=B
 \iff \Theta B\Theta^{-1}=B^\dagger\\
 &\iff \Theta D\Theta^{-1}=D,\quad \Theta H\Theta^{-1}=H.
\end{align*}
The first equivalence uses $KB^\dagger K=B^{\mathsf T}$.
Also $U\in\mathcal L_*(A)$ exactly when $\Theta$ commutes with $A$.

\emph{From a real spectrum to a Hermitian pair.}
For $A\in\RR$ order its distinct eigenvalues arbitrarily.
Starting at $F_0=0$, for each successive $\lambda$ adjoin
$\ker(A-\lambda I)^k$ to the sum of the completed earlier primary
spaces, for increasing $k$ until the primary space is exhausted.
Omit repetitions. This gives a flag with
$(A-\lambda_j I)F_j\subseteq F_{j-1}$, where $\lambda_j$ is the
eigenvalue at step $j$. Let $P_j$ project orthogonally onto
$F_j\ominus F_{j-1}$. The matrix of $A$ in these subspaces is
block upper triangular with diagonal blocks $\lambda_j I$.
Put
\[
 D=\sum_j jP_j,\qquad H=A+A^\dagger.
\]
A commuting antiunitary preserves every $F_j$ because the eigenvalues
are real, and it preserves the orthogonal differences by isometry.
It therefore fixes $D,H$. Conversely, fixing $D$ fixes all its
spectral projections $P_j$ because the labels $j$ are distinct and
real. Fixing $H$ as well recovers $A$ from
\[
 A=\sum_j\lambda_jP_j+\sum_{i<j}P_iHP_j .
\]
Consequently $\mathcal L_*(A)=\mathcal L_{\mathsf T}(D+\mathrm iH)$,
including when $A$ is defective.

\emph{From a Hermitian pair to a diagonalizable matrix.}
Given $B=D+\mathrm iH$, decompose each eigenspace of $D$ further
into the eigenspaces of the Hermitian compression of $H$ to it.
Let $P_1,\ldots,P_r$ be the orthogonal projections onto the resulting
nonzero subspaces, ordered arbitrarily. Thus
\[
 \sum_j P_j=I,\qquad D=\sum_j d_jP_j,\qquad P_jHP_j=h_jP_j
 \quad(d_j,h_j\in\R).
\]
An antiunitary fixing $D,H$ preserves each eigenspace of $D$, its
orthogonal projector and the corresponding compression of $H$.
Hence it preserves each $P_j$, even when the original eigenvalues
of $D$ repeat. Set
\[
 D_0=\sum_j jP_j,\qquad A=D_0+\sum_{i<j}P_iHP_j .
\]
Every such antiunitary commutes with $A$. The diagonal blocks of
$A$ are $jI$ with distinct labels $j$. For eigenvalue $j$, back substitution
sets all components after $j$ to zero, leaves the $j$th component
free and uniquely determines the preceding ones. Thus $A\in\QQ$.
Moreover the first $j$ eigenspaces together span
$\bigoplus_{i\leq j}\operatorname{ran}P_i$.
Every antiunitary commuting with $A$ preserves these partial sums
and their orthogonal differences. It fixes every $P_j$, hence $D$
and also
\[
 H=\sum_j h_jP_j+A+A^\dagger-2D_0 .
\]
This proves $\mathcal L_{\mathsf T}(B)=\mathcal L_*(A)$.
Since $\QQ\subseteq\RR$, the two constructions prove
\eqref{eq:coefficient-transfer}.
\end{proof}

\paragraph{Consequences for the threshold.}
The existence of a unitary coefficient together with the absence
of a symmetric one is preserved in both directions. It follows that
\[
 (\QQ\cap\UA)\setminus\US\ne\varnothing
 \iff (\RR\cap\UA)\setminus\US\ne\varnothing
 \iff \VT\setminus\VS\ne\varnothing .
\]
Thus the transpose result \cite[Corollary~2.3 and Sec.~7]{GarciaTener}
gives the lower bound through seven and attainment in $\QQ$ at eight.
The reverse construction always gives a diagonalizable matrix.
For defective attainment the kernels of $T(0)^k$ in
\cref{prop:real-spectrum-unitary-square-gap} supply the required
flag independently. The transfer provides no prescribed adjoint
coefficient and makes no assertion about the two diamonds on
\emph{one and the same} matrix. Those questions require
\cref{thm:adjoint-antiunitary-eight,thm:gi-uv-full}.

\paragraph{Adding the adjoint constraint.}
The additional adjoint constraints have the same sharp onset eight,
proved constructively in \cref{thm:adjoint-antiunitary-eight}.
In particular,
\begin{equation}
 \HH\subsetneq\QQ\cap\JO\cap\US
 \subseteq\QQ\cap\JO\cap\UA
 \subseteq\QQ\cap\JO\qquad(n\geq2).
 \label{eq:UAp-shared-spectral-chain}
\end{equation}
The first inclusion is strict already in dimension two:
the real witness $\wmat{433B|B}$ from
\cref{prop:hierarchy-H-common-gap} lies in $\US$ via $K$.
The middle inclusion is equality through seven and strict from eight
by \cref{thm:adjoint-antiunitary-eight}.
The final inclusion is equality through three and strict from four,
as proved in \cref{sec:RJ-antiunitary-refinement}.
The same chain and thresholds hold with $\JS$ in place of $\JO$.
Indeed, $\wmat{433B|B}$ and $\wmat{3030|-}$ have symmetric orthogonal
adjoint witnesses by \eqref{eq:junction-nonhermitian-witness} and
\eqref{eq:UA-J-separation-four}. The matrices $\wmat{313O|B}$ and
$\wmat{113O|B}$ realize the two spectral layers of the square gap
even after imposing $\JS$.

\paragraph{Local witness key.}
The following witnesses certify the indicated intersections and
exclusions. Their base sizes and definition links are explicit; scalar
extensions follow \cref{sec:witness-extension-rule}.
\begin{center}\small
\begin{tabularx}{\linewidth}{@{}Xcl@{}}
\toprule Signed region & \shortstack{Witness\\size} & Witness and verification\\\midrule
$(\QQ\cap\UA)\setminus\US$ & 8 & $\wmat{320O|-}$, \cref{prop:real-spectrum-unitary-square-gap}\\
$((\RR\setminus\QQ)\cap\UA)\setminus\US$ & 8 & $\wmat{121O|S}$, same proposition\\
$(\QQ\cap\UA)\setminus\JO$ & 2 & $\wmat{331B|S}$, \cref{sec:RU-adjoint-exclusion}\\
$(\QQ\cap\UA)\setminus\mathcal J$ & 3 & $\wmat{330B|-}$, same argument\\
$\QQ\cap\US$ & 2 & $\wmat{433B|B}$, \cref{prop:hierarchy-H-common-gap}\\
$(\RR\setminus\QQ)\cap\US$ & 2 & $\wmat{233B|B}$, \cref{sec:two-adjoint-local}\\
$\US\setminus\RR$ & 2 & $\wmat{033B|B}$, \cref{sec:two-adjoint-local}\\
$\QQ\setminus\UA$ & 3 & $\wmat{3200|S}$, \eqref{eq:UA-PT-separation-three}\\
$(\QQ\cap\JO\cap\UA)\setminus\US$ & 8 & $\wmat{313O|B}$, \cref{thm:adjoint-antiunitary-eight}\\
$((\RR\setminus\QQ)\cap\JO\cap\UA)\setminus\US$ & 8 & $\wmat{113O|B}$, same theorem\\
\bottomrule
\end{tabularx}
\end{center}
The two adjoint exclusions have different sharp thresholds because
$\JO\subsetneq\mathcal J=\GG$ at size two.

\subsubsection{All main-sequence and antiunitary positions}
\label{sec:gi-ru-full}
For $X=\RR,\Nzero,\QQ,\QD$, the three branch levels give
\[
 X\cap\UA\supseteq (X\cap\US)\cup(X\cap\UO)
 \supseteq X\cap\PTO .
\]
The intermediate overlap $X\cap\US\cap\UO$ allows separate
witnesses and may exceed the endpoint $X\cap\PTO$, which
requires a common witness. On $\HH$ the
parent and the union both reduce to $\HH$ because $\HH\subseteq\US$.
The orthogonal test there selects $\HH\cap\EE$ by
\eqref{eq:gi-rv-endpoints}. On $\RSym$ both arms are automatic.

\begin{theorem}[Exact main-sequence and antiunitary positions]
\label{thm:gi-ru-full}
The numbers of attainable pairs $(s,u)$ inside $\GG$ are
$1,12,18,20,28$ for $n=1,2,3,4\text{--}7,\geq8$, respectively.
For each of the four choices of $X$ above, the first inclusion is
strict exactly from size eight and the second exactly from size two.
\end{theorem}
\begin{table}[!htbp]\centering\small
\caption{Exact $(s,u)$ inside $\GG$. The least size follows each
witness code in brackets. A dash indicates impossibility.
A plain $\bcode2$ in the $u$ slot selects all three framed columns.}
\label{tab:gi-ru-full}
\renewcommand{\arraystretch}{1.45}\setlength{\tabcolsep}{3pt}
\begin{tabular*}{\linewidth}{@{\extracolsep{\fill}}cccccc@{}}
\toprule
$s\backslash u$ & $0$ & $1$ & $\sqdepth$ & $\cirdepth$ & $\bothdepth$\\\midrule
$0$ & $\wcode{0000|-}\,[3]$ & $\wcode{0011|B}\,[4]$ & $\wcode{003S|S}\,[2]$ & $\wcode{013O|B}\,[4]$ & $\wcode{033B|B}\,[2]$\\
$1$ & $\wcode[2]{1000|-}\,[3]$ & $\wcode{1001|-}\,[8]$ & $\wcode{101S|B}\,[2]$ & $\wcode{120O|-}\,[8]$ & $\wcode{133B|B}\,[2]$\\
$2$ & $\wcode{2000|-}\,[3]$ & $\wcode{2001|-}\,[8]$ & $\wcode{201S|B}\,[2]$ & $\wcode{220O|-}\,[8]$ & $\wcode{233B|B}\,[2]$\\
$3$ & $\wcode{3000|3}\,[3]$ & $\wcode{3001|-}\,[8]$ & $\wcode{321S|S}\,[2]$ & $\wcode[2]{320O|-}\,[8]$ & $\wcode{333B|B}\,[2]$\\
$4$ & $\wcode{4000|-}\,[3]$ & $\wcode{4011|S}\,[8]$ & $\wcode{421S|S}\,[2]$ & $\wcode{423O|B}\,[8]$ & $\wcode{433B|B}\,[2]$\\
$5$ & -- & -- & $\wcode{503S|S}\,[3]$ & -- & $\wcode{533B|B}\,[2]$\\
$6$ & -- & -- & -- & -- & $\wcode{633B|3}\,[1]$\\
\bottomrule
\end{tabular*}
\end{table}
\FloatBarrier
\begin{proof}
\emph{Lower bounds and exclusions.}
The Hermitian identities and $s=6\Rightarrow u=\bothdepth$ exclude seven cells. At size one the
scalar is real, and at two $\UA=\US=\GG$ and $\HH\subseteq\PTO$.
Through size three $\UA=\US$ by \cref{prop:diamond-U}. On $\RR$
the same equality of the two tests persists through seven by
\cref{prop:real-spectrum-unitary-square-gap}. These are all the
lower bounds.

\emph{Previously verified witnesses.}
For $s=0$ use \eqref{eq:junction-four-exterior},
\cref{sec:diamond-U} and $J_0$. The symmetric-only and
double-frame columns use the two- and three-dimensional witnesses
in \cref{tab:gi-re-full}, with \eqref{eq:UA-oblique-two}
for $(3,\sqdepth)$. For $(3,0)$ and $(4,0)$ the first column
of \cref{tab:gi-re-full} also applies.

\emph{The two defective layers outside the parent.}
For $a=0,1$ put
\[
 \widetilde W_a=\begin{pmatrix}0&1+\mathrm i&1\\0&0&2\\0&0&a\end{pmatrix}.
\]
Here $\widetilde W_0=\wmat[2]{1000|-}$ and $\widetilde W_1=\wmat{2000|-}$.
For $a=0$ the nilpotency index is three. For $a=1$ the zero
eigenvalue has a double block and the other eigenvalue is simple.
Thus the two depths are $1,2$. We have
$\tr(\widetilde W_a^2\widetilde W_a^\dagger)=2+6a+2\mathrm i$, excluding $\UA$ and
$\mathcal J$ by the mixed trace test. The cubes of
$\widetilde W_a\widetilde W_a^\dagger-\widetilde W_a^\dagger \widetilde W_a$ have traces $-48,-42$,
excluding $\VT$. Finally a real coefficient would commute with
$X=\operatorname{Re}\widetilde W_a$ and anticommute with $E_{12}$.
It preserves $\ker X^2=\langle e_1,e_2\rangle$, where $X$ restricts
to $E_{12}$. On that plane the coefficient would both commute and
anticommute with $E_{12}$, so it annihilates $e_1$. This proves $e=0$.

\emph{A double block at zero and its two neighbouring layers.}
Write $Z=\diag(1,-1)$ and let $F$ exchange two coordinates. For
$t=0,3$ set
\[
 T_t=\begin{pmatrix}
 0&I_2&\mathrm iZ&0\\
 0&tI_2&I_2&J_0\\
 0&0&I_2&I_2\\
 0&0&0&2I_2
 \end{pmatrix}.
\]
The three matrices $T_0+I_8,T_0,T_3$ have $s=1,2,3$,
respectively. Indeed $T_0$ has two double blocks at zero and
semisimple eigenvalues $1,2$. For $T_3$ each diagonal scalar has
a two-dimensional eigenspace by back substitution, and the
unpaired entries exclude $\QD$.

For $T_0$ the first two coordinate pairs in the invariant flag are
$\ker T_0$ and $\ker T_0^2$ in cumulative order. Adding the
eigenspace for $1$ gives the first three pairs. For $T_3$ use the
successive sums of eigenspaces in diagonal order. The flag proof of
\cref{prop:real-spectrum-unitary-square-gap} now applies unchanged.
The only unitary conjugation coefficients are $z(I_4\otimes J_0)$,
$|z|=1$. Thus $u=\cirdepth$. A real involutory parity is
\[
 \mathcal P=I_4\otimes F+
 \frac{E_{14}+2E_{24}}{2-t}\otimes Z .
\]
Indeed $FZ=-ZF$ gives $\mathcal P^2=I$, and the two correction
blocks cancel the commutator $J_0F-FJ_0=2Z$ in the intertwining
equation. Consequently $e=2$. The traces of the cubes of
$T_tT_t^\dagger-T_t^\dagger T_t$ are $-24,48$ at $t=0,3$.
These exclude $\mathcal J$ and $\VT$.

\emph{Removing the real coefficient.}
Put $x=e_1+\mathrm i e_3+e_5$ and $L=I_8-2xx^\dagger/3$.
Replace the preceding three matrices by their conjugates under
the unitary $L$. This preserves membership in $\UA$ and the
exclusions from $\US,\mathcal J,\VT$. With $Y_t$ the entrywise
imaginary part of $LT_tL^\dagger$, multiplication gives
\[
 \tr Y_0^3=-8/27,\qquad \tr Y_3^3=-80/27 .
\]
A real invertible conjugation coefficient would make $Y_t$
similar to $-Y_t$, so $e=0$ and $u=1$. The first diagonal
entry has imaginary part $-8/9$, keeping the diagonalizable
example outside $\QD$. Real shifts leave these obstructions intact.

\emph{Retaining the positive diagonal metric.}
Take $A=\wmat{423O|B}$ from \eqref{eq:H-neighbour-eight}.
The proof there gives a scalar unitary commutant and hence
uniqueness up to phase of the adjoint and transpose witnesses $M$
and $MS$. Put
\[
 D=\diag(\mathrm i,1,\mathrm i,1,1,\mathrm i,1,1),
 \qquad B=\wmat{4011|S}=DAD^\dagger=X+\mathrm iY,
 \quad X,Y\ \text{real}.
\]
Unitary similarity preserves the two parent tests and their
symmetric arms. Here diagonality of $D$ also preserves the
positive diagonal metric. In particular
$B\in\UA\setminus\US$ and $B\in\VS$. Direct multiplication gives
$\tr(X^2Y^2XY)=-16$, excluding $\EE$ because a real invertible
coefficient would fix $X$ and reverse $Y$. Thus $u=1$.
The unique adjoint and transpose witnesses up to phase are now
$DMD^\dagger$ and $D(MS)D^{\mathsf T}$. Each has both a nonzero
real entry and a nonzero purely imaginary entry, so neither can
be made real by a common phase. This gives $j=1$ and
$v=\sqdepth$. Separated real scalar extension preserves every
entry of the table.
\end{proof}

\begin{proposition}[Separating the two witnesses along the main sequence]
\label{prop:gi-rub}
The exact double-frame column $u=\bothdepth$ of
\cref{tab:gi-ru-full} splits as follows. Each entry is a minimum
size and a dash means impossible.
\[
\begin{array}{c|ccccccc}
 &s=0&1&2&3&4&5&6\\ \hline
 e=1 &2&6&6&6&8&8&\text{--}\\
 e=2 &4&4&4&4&6&\text{--}&\text{--}\\
 e=3 &2&2&2&2&2&2&1
\end{array}
\]
Consequently, for $X=\RR,\Nzero,\QQ$ the equality
$X\cap\US\cap\UO=X\cap\PTO$ holds exactly through size three.
For $X=\QD$ it holds exactly through five, for $\HH$ exactly through seven and
for $\RSym$ in every size.
\end{proposition}
\begin{proof}
\emph{Existing bounds and witnesses.}
The orthogonal arm implies $e\geq1$. For $e=1,3$ the minima and
witnesses in \cref{tab:gi-re-full} already have $u=\bothdepth$.
For $e=2$, \cref{prop:hierarchy-PT-US-gap} excludes sizes below
four and gives $\wmat{023B|B}$ at size four. Hermitian matrices
with parity always have orthogonal parity by \cref{lem:polar-parity}.

\emph{The extra lower bound at $s=4$.}
Suppose $A\in\QD\cap\UO$ with $n\leq5$. Normalize the orthogonal
coefficient as in \eqref{eq:JO-normalized-count-types}. Only its
skew block can obstruct orthogonal parity. If present, it has size two
or four, and its matrix $B$ satisfies $B\Omega=\Omega B^*$ with
$\Omega=I_m\otimes J_0$ for $m=1,2$ after real orthogonal
reordering. Because the decomposition reduces $A$, compressing
the original positive diagonal metric gives a real positive
symmetric metric $G$ for $B$. The antiunitary $\Omega K$
commutes with $B$ and $B^\dagger$. Hence
\[
 G_0=\tfrac12(G+\Omega G\Omega^{\mathsf T})
\]
is still a real positive metric and commutes with $\Omega$.
Each real eigenspace of $G_0$ has an orthonormal basis of pairs
$x,-\Omega x$. In this basis $G_0^{1/2}=D$ is scalar on each
pair and $H=DBD^{-1}$ is Hermitian with $H\Omega=\Omega H^*$.

Every diagonal two-dimensional block of $H$ is a real scalar
by Hermiticity and \eqref{eq:ER-negative-two}. This settles $m=1$.
For $m=2$ the upper off-diagonal block has form
$X+\mathrm iY$, where $X=aI_2+bJ_0$ and $Y=cZ+dF$ are real.
We seek symmetric orthogonal matrices $R_1,R_2$ with
\[
 R_1X=XR_2,\qquad R_1Y=-YR_2 .
\]
If $X=0$ take $R_1=-R_2=I_2$. Otherwise $X$ is a scalar
multiple of an orthogonal matrix and $X^{-1}Y$ is symmetric
traceless. In an orthonormal eigenbasis of $X^{-1}Y$ take $R_2$
to exchange the axes, and put $R_1=XR_2X^{-1}$. These choices
solve both equations. The lower block follows by taking adjoints.
Thus $R_1\oplus R_2$ is an orthogonal parity for $H$ commuting
with $D$, so it also works for $B$. Combining the two summands
proves $\QD\cap\UO=\QD\cap\PTO$ through size five.

\emph{Three size-four witnesses.}
For $d=1/2,1$ put
\[
 A_d=\begin{pmatrix}\mathrm iZ&I_2+\mathrm iF\\
 d(I_2-\mathrm iF)&J_0\end{pmatrix},\qquad
 M_d=\begin{pmatrix}F&(d-1)Z\\(d-1)Z&F\end{pmatrix}.
\]
Then $A_d^2=(2d-1)I_4$ and $A_d$ has orthogonal conjugation
coefficient $\Omega=I_2\otimes J_0$. An orthogonal coefficient
must commute with the real part $X$ and its transpose. As
$X+X^{\mathsf T}=(1+d)F\otimes I_2$ it has block form
$\left(\begin{smallmatrix}U&V\\V&U\end{smallmatrix}\right)$.
The upper right block of commutation with $X$ gives $VJ_0=0$,
so $V=0$ and $UJ_0=J_0U$. Anticommutation with the imaginary
part gives $UZ=-ZU$, leaving $U=\pm J_0$. Neither choice is an
involution. Real parity follows from \cref{lem:ER-negative-four-parity}
and membership in $\US$ from \cref{prop:real-spectrum-unitary-square-gap}.
Since $A_d M_d=M_d A_d^\dagger$ and
$M_d^2=(1+(d-1)^2)I_4$, normalization gives a symmetric
orthogonal adjoint witness. Its product with $\Omega$ gives a
real orthogonal transpose witness, and $\VT=\VS$ at size four.
Thus $I_4+A_{1/2},A_{1/2},A_1$ have codes
$\wcode{123B|B},\wcode{223B|B},\wcode{323B|B}$, respectively.
The nonreal diagonal excludes $\QD$ in the last case.

\emph{The first diagonal-metric example.}
Put $D=\diag(1,2,1)\otimes I_2$ and
\[
 H=\begin{pmatrix}
 I_2&I_2&I_2+\mathrm iF\\
 I_2&2I_2&\mathrm iZ\\
 I_2-\mathrm iF&-\mathrm iZ&3I_2
 \end{pmatrix},\qquad
 A=\wmat{420B|-}=D^{-1}HD .
\]
Here $D^2$ is a metric and $I_3\otimes J_0$ an orthogonal
conjugation coefficient. Write $2\operatorname{Re}A=C\otimes I_2$,
where
\[
 C=\begin{pmatrix}2&4&2\\1&4&0\\2&0&6\end{pmatrix}.
\]
Every such coefficient commutes with $C\otimes I_2$ and
$C^{\mathsf T}\otimes I_2$. It preserves
$\ker(C-C^{\mathsf T})\otimes\R^2=e_3\otimes\R^2$.
Since $\det[e_3,Ce_3,C^2e_3]=4$, it is $I_3\otimes U$.
The two imaginary edges force $U$ to anticommute with $F,Z$,
leaving only $\pm J_0$. Thus $A\notin\PTO$. On the other hand
$H\in\HH\cap\EE$ admits parity by \cref{thm:ER-H-seven-collapse},
which transfers to $A$ by real similarity. Membership in $\US$
again follows from the real-spectrum threshold. Finally
$\tr((AA^\dagger-A^\dagger A)^3)=-1215/2$ excludes both
$\mathcal J$ and $\VT$. Separated real scalar extensions
preserve all entries.
\end{proof}

\subsection{Main sequence and transpose symmetry \texorpdfstring{$(s,v)$}{(s,v)}}
\label{sec:gi-rv-full}
The $(s,v)$ comparison completes the four pairs involving the main
sequence. We work inside $\GG$ throughout, leaving the exterior
transpose positions to \cref{sec:gi-ambient}. For each
$X\in\{\RR,\Nzero,\QQ,\QD,\HH,\RSym\}$ the three levels give
\[
 X\cap\VT\ \supseteq\
 (X\cap\VS)\cup(X\cap\VO)\ \supseteq\ X\cap\CSym .
\]
The middle level asks for either arm. To test the separate arms,
use the symmetric and real subspaces of $\mathcal L_{A^{\mathsf T}}$
from \cref{sec:diamond-intersections}. Apply the main-sequence tests in \cref{prop:Nzero-test,thm:QD-cycles}
to the same matrix. In particular,
$\Nzero$ allows a double Jordan block at zero even when the
transpose witness is skew-symmetric. The last three rows use the
endpoint identities in \eqref{eq:gi-rv-endpoints}.
\begin{center}\small
\renewcommand{\arraystretch}{1.28}
\begin{tabular*}{.94\linewidth}{@{\extracolsep{\fill}}lccccc@{}}
\toprule
$\cap$ & $\VT$ & $\VS\cup\VO$ & $\CSym$ & $\VS$ & $\VO$\\\midrule
$\RR$ & $\loc{1000|1}$ & $\loc{1000|2}$ & $\loc{1000|3}$ & $\loc{1000|S}$ & $\loc{1000|O}$\\
$\Nzero$ & $\loc{2000|1}$ & $\loc{2000|2}$ & $\loc{2000|3}$ & $\loc{2000|S}$ & $\loc{2000|O}$\\
$\QQ$ & $\loc{3000|1}$ & $\loc{3000|2}$ & $\loc{3000|3}$ & $\loc{3000|S}$ & $\loc{3000|O}$\\
$\QD$ & $\loc{4000|1}$ & $\loc{4000|2}$ & $\RSym$ & $\loc{4000|S}$ & $\loc{4000|O}$\\
$\HH$ & $\HH$ & $\HH$ & $\RSym$ & $\HH$ & $\loc{5100|.}$\\
$\RSym$ & $\RSym$ & $\RSym$ & $\RSym$ & $\RSym$ & $\RSym$\\
\bottomrule
\end{tabular*}
\end{center}

\begin{figure}[!htbp]\centering
{\small \armkey{R}{$\RR$}\quad
\armkey{Q}{$\QQ$}\quad
\armkey{H}{$\HH$}\quad
\armkey{VT}{$\VT$}\quad
\armkey{VS}{$\VS$}\quad
\armkey{VO}{$\VO$}\quad
\armkey{CSym}{$\CSym$}\par}\medskip
\begin{minipage}[t]{.49\linewidth}\centering\small
\textbf{(a)}~$n=2$\enspace\textcolor{inkblue}{$\GG\subseteq\VS=\VT$}\par\smallskip
\begin{tikzpicture}[x=0.827cm,y=0.827cm]
\draw[rounded corners=4pt,draw=inkblue!55,line width=.55pt] (-4.5,-3.45) rectangle (4.5,3.45);
\path[armRline,fill=armR,fill opacity=0.066] (-1,0) circle (3);
\path[armQline,fill=armQ,fill opacity=0.038] (-1,0) circle (2.25);
\path[armVOline,fill=armVO,fill opacity=0.108] (1,-0.2) circle (2.65);
\path[armHline,fill=armH,fill opacity=0.14] (-0.44,0.8) circle (0.64);
\path[armCSymline,fill=armCSym,fill opacity=0.22] (0.98,0.37) ellipse [x radius=1.52,y radius=0.57];
\node[minimum] at (3.503,2.453) {$2$};
\node[minimum] at (-3.605,0.307) {$2$};
\node[minimum] at (2.736,-0.767) {$2$};
\node[minimum] at (1.048,-1.636) {$2$};
\node[minimum] at (-2.429,0.204) {$2$};
\node[minimum] at (-0.384,-1.073) {$2$};
\node[minimum] at (0.639,0.256) {$2$};
\node[minimum] at (1.611,0.307) {$2$};
\node[minimum] at (2.224,0.409) {$2$};
\node[minimum] at (-0.639,0.971) {$2$};
\node[minimum] at (-0.179,0.511) {$1$};
\node[minimum] at (1.048,1.636) {$2$};
\EulerTag{\RR}{-3.98,1.83}{-3.71892,1.26785}
\EulerTag{\QQ}{-3.8,-2.2}{-2.77302,-1.38524}
\EulerTag{\VO}{3.74,-2.31}{3.22248,-1.64329}
\EulerTag{\HH}{-1.37,2.59}{-0.71048,1.38004}
\EulerTag{\CSym}{3.97,1.08}{2.38932,0.58353}
\end{tikzpicture}\end{minipage}\hfill
\begin{minipage}[t]{.49\linewidth}\centering\small
\textbf{(b)}~$3\leq n\leq 7$\enspace\textcolor{inkblue}{$\VT=\VS$}\par\smallskip
\begin{tikzpicture}[x=0.827cm,y=0.827cm]
\draw[rounded corners=4pt,draw=inkblue!55,line width=.55pt] (-4.5,-3.45) rectangle (4.5,3.45);
\path[armRline,fill=armR,fill opacity=0.066] (-1,0) circle (3);
\path[armQline,fill=armQ,fill opacity=0.038] (-1,0) circle (2.25);
\path[armVSline,fill=armVS,fill opacity=0.105] (1,0) circle (3);
\path[armVOline,fill=armVO,fill opacity=0.108] (1,-0.4) circle (2.15);
\path[armHline,fill=armH,fill opacity=0.14] (-0.44,0.8) circle (0.64);
\path[armCSymline,fill=armCSym,fill opacity=0.22] (0.98,0.37) ellipse [x radius=1.52,y radius=0.57];
\node[minimum] at (-3.78,2.68) {$3$};
\node[minimum] at (-3.605,-0.307) {$3$};
\node[minimum] at (2.429,1.942) {$2$};
\node[minimum] at (-0.23,-2.453) {$2$};
\node[minimum] at (1.202,-1.431) {$2$};
\node[minimum] at (2.531,-0.664) {$2$};
\node[minimum] at (-2.634,0) {$3$};
\node[minimum] at (-1.509,0.358) {$2$};
\node[minimum] at (-0.077,-1.022) {$2$};
\node[minimum] at (0.639,0.256) {$2$};
\node[minimum] at (1.611,0.307) {$2$};
\node[minimum] at (2.224,0.409) {$2$};
\node[minimum] at (-0.23,1.022) {$2$};
\node[minimum] at (-0.179,0.511) {$1$};
\node[minimum] at (-0.844,1.022) {$3$};
\node[minimum] at (0.435,1.278) {$2$};
\node[minimum] at (1.253,1.329) {$2$};
\node[minimum] at (0.435,2.198) {$2$};
\EulerTag{\RR}{-3.98,1.83}{-3.71892,1.26785}
\EulerTag{\QQ}{-3.8,-2.2}{-2.77302,-1.38524}
\EulerTag{\VS}{3.94,2.06}{3.5715,1.54511}
\EulerTag{\VO}{3.74,-2.31}{2.80314,-1.57097}
\EulerTag{\HH}{-1.37,2.59}{-0.71048,1.38004}
\EulerTag{\CSym}{3.97,1.08}{2.38932,0.58353}
\end{tikzpicture}\end{minipage}\par\medskip
\begin{minipage}[t]{.99\linewidth}\centering\small
\textbf{(c)}~$n\geq 8$\par\smallskip
\begin{tikzpicture}[x=0.925cm,y=0.925cm]
\draw[rounded corners=4pt,draw=inkblue!55,line width=.55pt] (-4.5,-3.45) rectangle (4.5,3.45);
\path[armRline,fill=armR,fill opacity=0.066] (-1,0) circle (3);
\path[armQline,fill=armQ,fill opacity=0.038] (-1,0) circle (2.25);
\path[armVTline,fill=armVT,fill opacity=0.055] (1,0) circle (3);
\path[armVSline,fill=armVS,fill opacity=0.105] (1,0.55) circle (2.13);
\path[armVOline,fill=armVO,fill opacity=0.108] (1,-0.55) circle (2.13);
\path[armHline,fill=armH,fill opacity=0.14] (-0.44,0.8) circle (0.64);
\path[armCSymline,fill=armCSym,fill opacity=0.22] (0.98,0.37) ellipse [x radius=1.52,y radius=0.57];
\node[minimum] at (-3.78,2.68) {$3$};
\node[minimum] at (-3.605,-0.307) {$3$};
\node[minimum] at (3.554,0) {$8$};
\node[minimum] at (-0.435,-2.402) {$8$};
\node[minimum] at (1.969,-1.891) {$8$};
\node[minimum] at (0.639,-2.044) {$8$};
\node[minimum] at (-2.634,0) {$3$};
\node[minimum] at (-1.509,0) {$8$};
\node[minimum] at (-0.281,-1.687) {$8$};
\node[minimum] at (0.384,-0.818) {$2$};
\node[minimum] at (1.457,-0.92) {$2$};
\node[minimum] at (2.429,-0.358) {$2$};
\node[minimum] at (0.639,0.256) {$2$};
\node[minimum] at (1.611,0.307) {$2$};
\node[minimum] at (2.224,0.409) {$2$};
\node[minimum] at (1.969,1.891) {$2$};
\node[minimum] at (-0.077,1.022) {$2$};
\node[minimum] at (-0.179,0.511) {$1$};
\node[minimum] at (-0.741,1.073) {$3$};
\node[minimum] at (0.537,1.227) {$2$};
\node[minimum] at (1.355,1.227) {$2$};
\node[minimum] at (-0.179,1.738) {$2$};
\node[minimum] at (0.639,2.044) {$2$};
\node[minimum] at (-0.435,2.402) {$8$};
\EulerTag{\RR}{-3.98,1.83}{-3.71892,1.26785}
\EulerTag{\QQ}{-3.8,-2.2}{-2.77302,-1.38524}
\EulerTag{\VT}{3.94,2.06}{3.5715,1.54511}
\EulerTag{\VS}{2.87,2.98}{2.25198,2.27321}
\EulerTag{\VO}{3.74,-2.31}{2.78637,-1.71008}
\EulerTag{\HH}{-1.37,2.59}{-0.71048,1.38004}
\EulerTag{\CSym}{3.97,1.08}{2.38932,0.58353}
\end{tikzpicture}\end{minipage}
\caption[The main sequence and the transpose arms]{The main sequence and the transpose arms in $\GG$.
Numbers give minimum sizes. In (a) and (b) the dashed blue contour
lies inside $\VS$. In (c) both choices of the orthogonal test occur
in $\VT\setminus\VS$. For the finer spectral levels see
\cref{tab:gi-rv-full}.}
\label{fig:Euler-R-V}
\end{figure}
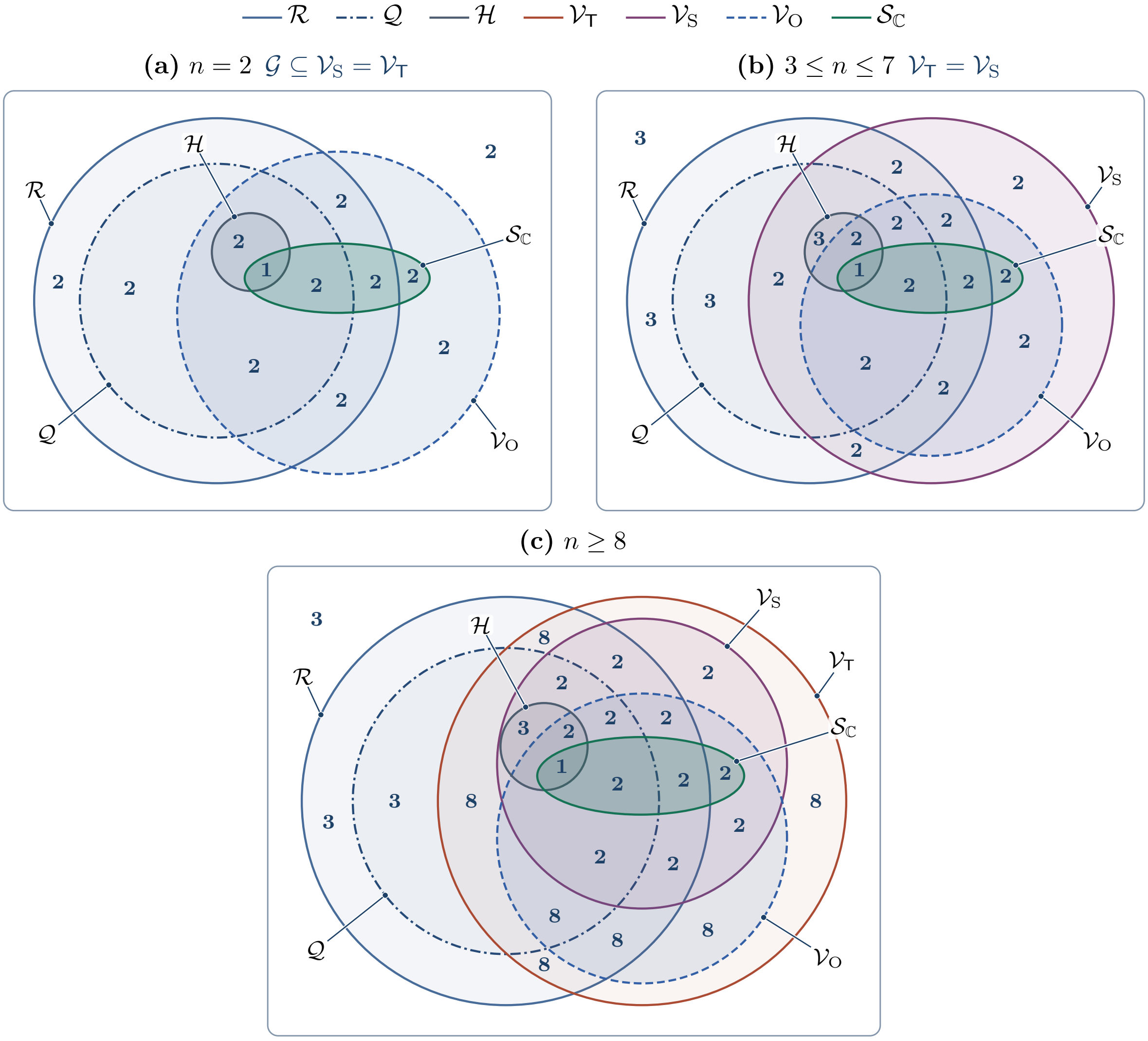

\FloatBarrier
\Needspace{44\baselineskip}
\paragraph{The main sequence and both transpose arms.}
\Cref{fig:Euler-R-V} keeps $\RR,\QQ,\HH$ and the full transpose
branch inside $\GG$. The green disc marks $\CSym\cap\GG$.
Its overlap with $\HH$ gives $\RSym$. The orthogonal arm separates
from the symmetric arm already at two.
\FloatBarrier

\begin{theorem}[Exact main-sequence and transpose positions]
\label{thm:gi-rv-full}
Inside $\GG$ the numbers of distinct pairs $(s,v)$ at
$n=1,2,3\text{--}7,\geq8$ are respectively $1,16,22,32$.
Their first sizes are given in \cref{tab:gi-rv-full}.
Every pair persists in all larger sizes.
\end{theorem}
\begin{table}[!htbp]\centering\small
\caption{Exact $(s,v)$ inside $\GG$. A full witness code is followed
by its least size in brackets. A dash means impossible.
For a positive main-sequence test take its row and all lower rows.
A plain $\bcode2$ in the $v$ slot selects the three framed columns
and $v=3$.}
\label{tab:gi-rv-full}
\renewcommand{\arraystretch}{1.5}\setlength{\tabcolsep}{2pt}
\begin{tabular*}{\linewidth}{@{\extracolsep{\fill}}ccccccc@{}}
\toprule
$s\backslash v$ & $\varnothing$ & $1$ & $\sqdepth$ & $\cirdepth$ & $\bothdepth$ & $3$\\\midrule
$0$ & $\wcode{030B|-}\,[3]$ & $\wcode{031B|1}\,[8]$ & $\wcode{003S|S}\,[2]$ & $\wcode{032B|O}\,[8]$ & $\wcode{033B|B}\,[2]$ & $\wcode{033B|3}\,[2]$\\
$1$ & $\wcode{130B|-}\,[3]$ & $\wcode{131B|1}\,[8]$ & $\wcode{123S|S}\,[2]$ & $\wcode{132B|O}\,[8]$ & $\wcode{133B|B}\,[2]$ & $\wcode{133B|3}\,[2]$\\
$2$ & $\wcode{230B|-}\,[3]$ & $\wcode{231B|1}\,[8]$ & $\wcode{223S|S}\,[2]$ & $\wcode{232B|O}\,[8]$ & $\wcode{233B|B}\,[2]$ & $\wcode{233B|3}\,[2]$\\
$3$ & $\wcode{330B|-}\,[3]$ & $\wcode{331B|1}\,[8]$ & $\wcode{321S|S}\,[2]$ & $\wcode{332B|O}\,[8]$ & $\wcode{333B|B}\,[2]$ & $\wcode{333B|3}\,[2]$\\
$4$ & $\wcode{430B|-}\,[3]$ & $\wcode{431B|1}\,[8]$ & $\wcode{431B|S}\,[2]$ & $\wcode{432B|O}\,[8]$ & $\wcode{433B|B}\,[2]$ & --\\
$5$ & -- & -- & $\wcode{503S|S}\,[3]$ & -- & $\wcode{533B|B}\,[2]$ & --\\
$6$ & -- & -- & -- & -- & -- & $\wcode{633B|3}\,[1]$\\
\bottomrule
\end{tabular*}
\end{table}
\FloatBarrier
\begin{proof}
\emph{Exclusions and lower bounds.}
By \eqref{eq:gi-rv-endpoints} the only position with $s\geq4,v=3$
is $s=6$, and $\HH\cap\VO=\HH\cap\EE$.
This last intersection equals $\HH\cap\PTO$
through size seven and is strictly larger thereafter by
\cref{thm:ER-H-seven-collapse,ex:ER-H-eight}.
At size two it is all of $\HH$, since an orthogonal reflection in an
eigenline of the real symmetric part reverses the real skew part.
All scalars in $\GG$ are real. All two-dimensional matrices belong
to $\VS$, and $\VT=\VS$ through size seven by
\cref{prop:diamond-V}. These facts give all the dashes and lower bounds.

\emph{Small witnesses inside the parent.}
The last row uses $[1]$. The two Hermitian examples are
\cref{ex:hermitian-triangle} and \eqref{eq:junction-nonreal-Hermitian-witness}.
For $s=4$ use \cref{cor:diamond-V-positive}.
For $s=0$ the three size-two entries in column order are
$\wmat{003S|S}$ from \cref{prop:diamond-V}, $J_0$ and $\mathrm i F$.
For $s=3$ use \eqref{eq:UA-oblique-two}, the
\hyperref[ex:aux-triangular]{upper triangular $\wmat{333B|B}$} and
$\wmat{333B|3}=2F+\mathrm i Z$. The last matrix squares to $3I$,
has parity and adjoint witness $F$, and its nonreal diagonal
excludes $\QD$. In \eqref{eq:UA-oblique-two} a real transpose
witness would have to intertwine $E_{12}$ with $E_{21}$ and
commute with $\diag(0,1)$, which is impossible.

For $s=2$ the same three columns use
\[
 \wmat{223S|S}=\begin{pmatrix}3\mathrm i&9\\1&-3\mathrm i\end{pmatrix},
 \qquad \wmat{233B|B}=N_2,\qquad \wmat{233B|3}=F+\mathrm i Z .
\]
These are nonzero square-zero matrices. For the first, the real
part $X$ gives parity $X/3$ and $F$ implements the adjoint.
An orthogonal transpose witness would commute with $Z$ and so be
diagonal, contradicting $9\ne1$. An orthogonal conjugation witness
would anticommute with $Z$ and commute with $X$, again impossible
by the unequal magnitudes. The last matrix has parity and adjoint
witness $F$. Adding $I_2$ moves each of these three examples to
$s=1$ with the other four coordinates unchanged, since the defective
eigenvalue moves from zero to one.

\emph{Outside the parent.}
For $s=0,3$ use the matrix in \eqref{eq:intersections-real-triangle}
at parameter values $1,1/4$, respectively, extending the formula to the first
value. For parameter $t$ its eigenvalues are $2,2\pm\sqrt{1-3t^2}$.
The three-edge obstruction there excludes $\mathcal J$ and,
by reality, $\VT$. Opposite off-diagonal signs exclude $\QD$.
For $s=1$ use \cref{ex:short-orbit-words}. For $s=4$ use the
matrix $B$ verified below in \eqref{eq:H-neighbour-three}.
The remaining example
\[
 A=\wmat{230B|-}=\begin{pmatrix}0&1&2\\0&0&3\\0&0&1\end{pmatrix}
\]
has a double block at zero and a simple eigenvalue one.
Membership in $\VT$ would make $C=AA^\dagger-A^\dagger A$
unitarily similar to $-C^{\mathsf T}$, whereas $\tr C^3=-195$.

\emph{The two size-eight columns.}
For $s=0,4$ use \cref{prop:diamond-V,cor:diamond-V-positive}.
For the three intervening rows put
\[
 \begin{gathered}
 D_t=\begin{pmatrix}0&1\\0&t\end{pmatrix},\qquad
 B_t=D_t\oplus[1]\oplus[2],\qquad
 S=\begin{pmatrix}0&0&1&1\\0&0&1&0\\1&1&0&1\\1&0&1&0\end{pmatrix},\\
 P=\begin{pmatrix}I_4&S\\0&I_4\end{pmatrix},\qquad
 A_t=P(B_t\oplus B_t^{\mathsf T})P^{-1},\qquad
 \Omega=\begin{pmatrix}0&I_4\\-I_4&0\end{pmatrix}.
 \end{gathered}
\]
The three real matrices $A_0+I_8,A_0,A_3$ have $s=1,2,3$ in
that order by \cref{prop:Nzero-jordan,thm:quasi,thm:QD-cycles}.
For $A_3$ the
unpaired $(1,2)$ entry excludes $\QD$. Since $P\Omega P^{\mathsf T}
=\Omega$, each admits $\Omega$ as a transpose witness.

We show that a unitary $W$ commuting with $A_t$ is scalar for
$t=0,3$. Group the columns of $P$ as $P_0,P_1,P_2$ with indices
$(1,2,5,6),(3,7),(4,8)$, respectively. Their spans are the
spectral subspaces for the first block pair, for $1$ and for $2$.
Write $WP_a=P_a W_a$ and
\[
 C_{ab}=(P_a^{\mathsf T}P_a)^{-1}P_a^{\mathsf T}P_b .
\]
Since $W$ commutes with the orthogonal projection onto each
invariant subspace, $W_a C_{ab}=C_{ab}W_b$.
Moreover $W_0$ commutes with $D_t\oplus D_t^{\mathsf T}$.
Thus $W_1$ commutes with the two matrices
\[
 \begin{aligned}
 C_{12}C_{21}&=\begin{pmatrix}1/3&1/3\\1/12&1/3\end{pmatrix},\\
 C_{10}(D_t\oplus D_t^{\mathsf T})C_{01}
 &=\begin{pmatrix}(1+2t)/5&(2-t)/5\\0&(1+t)/4\end{pmatrix}.
 \end{aligned}
\]
They do not commute, as seen from the lower left entry of their
commutator. A nonscalar two-dimensional matrix has commutative
commutant, so $W_1$ is scalar. Since
$\det(P_1^{\mathsf T}P_2)=\det[P_0^{\mathsf T}P_1\ \ P_0^{\mathsf T}P_2]=-1$,
first $W_2$ and then $W_0$ equal the same scalar times the identity.

Every unitary transpose witness is therefore a phase multiple of
$\Omega$. Since adjoint and transpose agree on real matrices, the
three witnesses are $\wmat{132B|O},\wmat{232B|O},\wmat{332B|O}$ in order.
Conjugating each matrix by $\Phi_8$ from \eqref{eq:diamond-phase}
multiplies only one of the four nonzero pairs of $\Omega$ by
$\mathrm i$ under congruence. No phase makes it real, and skew
symmetry persists. The resulting witnesses have $v=1$.
Orthogonal parity $\Phi_8\Phi_8^{\mathsf T}$ persists, and the
adjoint witness remains unitary. A real orthogonal adjoint witness
together with that parity would give a real orthogonal transpose
witness, so $j=1$. The main-sequence depths are unchanged since
diagonal unitary similarity preserves positive diagonal metrics.
This proves the table. Separated real scalar extensions as in
\cref{thm:hierarchy-complete} preserve all five coordinates.
\end{proof}

At size two $\VS$ contains every matrix. At three the two
intersections $\RR\cap\VS$ and $\QQ\cap\VS$ are proper in their
respective spectral classes. The same witness
$\wmat{330B|-}\in\QQ\setminus\VT$ separates both by
\cref{tab:gi-rv-full}. On the complex-symmetric endpoint,
start with $\CSym\cap\CC$ and apply the real-spectrum test
for $\CSym\cap\RR$, adding diagonalizability for $\CSym\cap\QQ$.

\subsection{Real conjugation and adjoint symmetry \texorpdfstring{$(e,j)$}{(e,j)}}
\label{sec:branch-pair-E-J}
We now fix the real-conjugation coordinate $e$ and compare it
successively with $j,u,v$. For $(e,j)$ take one row test from
$\mathsf E,\mathsf P,\mathsf P_{\mathrm O}$ and pair it with the indicated
adjoint test. For example, $\PP\cap\JO$ requires
$\mathsf P\land\mathsf O$, while $\PP\cap\JS$ also requires a
symmetric orthogonal adjoint witness. The two witnesses may differ.
\Cref{tab:gi-ej-full} gives the exact pairs.
\begin{center}\small
\renewcommand{\arraystretch}{1.28}
\begin{tabular*}{.85\linewidth}{@{\extracolsep{\fill}}lcccc@{}}
\toprule
$\cap$ & $\mathcal J$ & $\JO$ & $\JS$ & $\HH$\\\midrule
$\EE$ & $\loc{0110|.}$ & $\loc{0120|.}$ & $\loc{0130|.}$ & $\loc{5100|.}$\\
$\PP$ & $\loc{0210|.}$ & $\loc{0220|.}$ & $\loc{0230|.}$ & $\loc{5300|.}$\\
$\PTO$ & $\loc{0310|.}$ & $\loc{0320|.}$ & $\loc{0330|.}$ & $\loc{5300|.}$\\
\bottomrule
\end{tabular*}
\end{center}

\FloatBarrier
\Needspace{26\baselineskip}
\paragraph{Euler projection at $n=2$.}
\label{sec:Euler-E-J}
\Cref{fig:Euler-ER-adjoint-two} keeps the full $e$ chain and
draws $\mathcal J,\JO,\HH$ on the adjoint side. The $\JS$ test
is left free inside $\JO$, and $\RSym$ is marked inside $\HH$.
Here $\mathcal J$ fills the frame, so only $\JO$ and $\HH$ need
separate adjoint contours.
\begin{figure}[!htbp]
\centering
\begin{tikzpicture}[x=.98cm,y=.98cm,every node/.style={text=black}]
\useasboundingbox (1,0) rectangle (15,8);
\draw[black!30,rounded corners=4pt,line width=.45pt] (1,0) rectangle (15,8);
\node[font=\large,anchor=west] at (1.8,7.3) {$\GG=\mathcal J=\UA=\US$};
\path[draw=eulerPTO!65!eulerER,fill=eulerPTO!65!eulerER,fill opacity=.055,line width=.8pt,dashed] (6,4) circle (3);
\path[draw=eulerER,fill=eulerER,fill opacity=.055,line width=.85pt] (8,4) circle (3);
\path[draw=eulerPT,fill=eulerPT,fill opacity=.065,line width=.85pt] (8,4) circle (2.5);
\path[draw=eulerPTO,fill=eulerPTO,fill opacity=.075,line width=.85pt] (8,4) circle (1.7);
\path[draw=eulerH,fill=eulerH,fill opacity=.09,line width=.85pt] (7.3,4) circle (0.7);
\path[draw=eulerSR,fill=eulerSR,fill opacity=.5,line width=.85pt] (7.3,3.8) circle (0.4);
\node[font=\small] at (7.3,4.48) {$\HH$};
\node[font=\scriptsize] at (7.3,3.8) {$\RSym$};
\node[font=\large] at (4,4) {$\JO$};
\EulerTag[\small]{\EE}{10.82,6.88}{10.1213,6.1213}
\EulerTag[\small]{\PP}{10.82,1.12}{9.7678,2.2322}
\node[font=\small] at (8.55,4) {$\PTO$};
\node[anchor=north west,align=left,text width=3.1cm,font=\small,fill=white,inner sep=5pt] at (11.3,6) {$\loc{0110|.}=\EE\cap\mathcal J$\\[3pt]
$\loc{0120|.}=\EE\cap\JO$\\[3pt]
$\loc{0210|.}=\PP\cap\mathcal J$\\[3pt]
$\loc{0220|.}=\PP\cap\JO$\\[3pt]
$\loc{0310|.}=\PTO\cap\mathcal J$\\[3pt]
$\loc{0320|.}=\PTO\cap\JO$\\[3pt]
$\loc{5100|.}=\HH\cap\EE$\\[3pt]
$\loc{5300|.}=\HH\cap\PTO$};
\end{tikzpicture}
\caption{The real conjugation/adjoint comparison for $n=2$. The frame is $\GG=\mathcal J=\UA=\US$. The nested $\EE\supsetneq\PP\supsetneq\PTO$ chain crosses $\JO$, and its Hermitian endpoint lies in $\PTO\cap\JO$. The real-symmetric core is proper. The plain codes in the right-hand key select the row/column intersections.}
\label{fig:Euler-two-adjoint-PT}
\label{fig:Euler-ER-adjoint-two}
\end{figure}
\FloatBarrier

\Needspace{26\baselineskip}
\emph{The same projection for $3\leq n\leq7$.}
In \cref{fig:Euler-adjoint-PT} both $\mathcal J$ and $\JO$
have their own boundaries. Restricting to $\HH$ makes the
three real-conjugation tests equivalent in this range.
\begin{figure}[!htbp]
\centering
\begin{tikzpicture}[x=.98cm,y=.98cm,every node/.style={text=black}]
\useasboundingbox (1,0) rectangle (15,8);
\draw[black!30,rounded corners=4pt,line width=.45pt] (1,0) rectangle (15,8);
\node at (2,7) {$\GG$};
\path[draw=eulerJ,fill=eulerJ,fill opacity=.055,line width=.85pt] (6,4) circle (3);
\path[draw=eulerER,fill=eulerER,fill opacity=.055,line width=.85pt] (8,4) circle (3);
% Clip every fill and its border to the same parent curves.
\begin{scope}
  \clip (8,4) circle (3);
  \path[draw=eulerPT,fill=eulerPT,fill opacity=.065,line width=.9pt] (8,4) ellipse [x radius=4.2,y radius=2.15];
\end{scope}
\begin{scope}
  \clip (8,4) ellipse [x radius=4.2,y radius=2.15];
  \draw[eulerPT,line width=.9pt] (8,4) circle (3);
\end{scope}
\begin{scope}
  \clip (8,4) circle (3);
  \clip (8,4) ellipse [x radius=4.2,y radius=2.15];
  \clip (7.7,3.4) ellipse [x radius=3.8,y radius=2];
  \path[draw=eulerPTO,fill=eulerPTO,fill opacity=.075,line width=.9pt] (7.7,4.6) ellipse [x radius=3.8,y radius=2];
\end{scope}
\begin{scope}
  \clip (8,4) ellipse [x radius=4.2,y radius=2.15];
  \clip (7.7,3.4) ellipse [x radius=3.8,y radius=2];
  \clip (7.7,4.6) ellipse [x radius=3.8,y radius=2];
  \draw[eulerPTO,line width=.9pt] (8,4) circle (3);
\end{scope}
\begin{scope}
  \clip (8,4) circle (3);
  \clip (7.7,3.4) ellipse [x radius=3.8,y radius=2];
  \clip (7.7,4.6) ellipse [x radius=3.8,y radius=2];
  \draw[eulerPTO,line width=.9pt] (8,4) ellipse [x radius=4.2,y radius=2.15];
\end{scope}
\begin{scope}
  \clip (8,4) circle (3);
  \clip (8,4) ellipse [x radius=4.2,y radius=2.15];
  \clip (7.7,4.6) ellipse [x radius=3.8,y radius=2];
  \draw[eulerPTO,line width=.9pt] (7.7,3.4) ellipse [x radius=3.8,y radius=2];
\end{scope}
\path[draw=eulerJO,fill=eulerJO,fill opacity=.035,dashed,line width=.8pt] (6,4) circle (2.3);
\path[draw=eulerH,fill=eulerH,fill opacity=.09,line width=.8pt] (5.4,4) circle (0.85);
\begin{scope}
  \clip (5.4,4) circle (0.85);
  \clip (8,4) circle (3);
  \clip (8,4) ellipse [x radius=4.2,y radius=2.15];
  \clip (7.7,3.4) ellipse [x radius=3.8,y radius=2];
  \path[fill=eulerSR,fill opacity=.22] (7.7,4.6) ellipse [x radius=3.8,y radius=2];
\end{scope}
\path[draw=eulerSR,fill=eulerSR,fill opacity=.5,line width=.7pt] (5.7,4) circle (0.5);
\EulerTag[\small]{\mathcal J}{2.2,5.4}{3.1809,5.0261}
\node at (8.5,6.5) {$\EE$};
\EulerTag[\small]{\JO}{2.2,2.6}{3.8387,3.2134}
\EulerTag[\small]{\HH}{3.15,6.38}{4.799,4.601}
\node at (9.5,2.5) {$\PP$};
\node at (10,4) {$\PTO$};
\node[font=\small] at (5.7,4) {$\RSym$};
\node[anchor=north west,align=left,text width=3.1cm,font=\small,fill=white,inner sep=5pt] at (11.3,6) {$\loc{0110|.}=\EE\cap\mathcal J$\\[3pt]$\loc{0120|.}=\EE\cap\JO$\\[3pt]$\loc{0210|.}=\PP\cap\mathcal J$\\[3pt]$\loc{0220|.}=\PP\cap\JO$\\[3pt]$\loc{0310|.}=\PTO\cap\mathcal J$\\[3pt]$\loc{0320|.}=\PTO\cap\JO$\\[3pt]$\loc{5100|.}=\HH\cap\EE$\\[3pt]$\loc{5300|.}=\HH\cap\PTO$};
\end{tikzpicture}
\caption{Real conjugation and adjoint branches for $3\leq n\leq7$. Both the unitary/real-orthogonal adjoint refinement and the real-invertible/PT/orthogonal-parity PT refinement are explicit. Within $\HH$, the $\EE$ and two PT boundaries coincide, giving $\cset{5100|.}=\cset{5300|.}$. The six upper intersections remain distinct as established by $\wcode{013B|B}$, $\wcode{323S|S}$, and $\wcode{331B|S}$; no real-spectrum restriction is imposed.}
\label{fig:Euler-adjoint-PT}
\end{figure}

\FloatBarrier

\Needspace{26\baselineskip}
\emph{The Hermitian overlap for $n\geq8$.}
Keep the same adjoint contours in \cref{fig:Euler-ER-adjoint-high}.
Inside $\HH$ the $\EE$ boundary now separates from both PT
boundaries, which continue to coincide there.
\begin{figure}[!htbp]
\centering
\begin{tikzpicture}[x=.98cm,y=.98cm,every node/.style={text=black}]
\useasboundingbox (1,0) rectangle (15,8);
\draw[black!30,rounded corners=4pt,line width=.45pt] (1,0) rectangle (15,8);
\node at (2,7) {$\GG$};
\path[draw=eulerJ,fill=eulerJ,fill opacity=.055,line width=.85pt] (6,4) circle (3);
\path[draw=eulerER,fill=eulerER,fill opacity=.055,line width=.85pt] (8,4) circle (3);
% Clip every fill and its border to the same parent curves.
\begin{scope}
  \clip (8,4) circle (3);
  \clip (8,4) ellipse [x radius=4.2,y radius=2.15];
  \path[draw=eulerPT,fill=eulerPT,fill opacity=.065,line width=.9pt] (7.7,3.4) ellipse [x radius=3.8,y radius=2];
\end{scope}
\begin{scope}
  \clip (8,4) ellipse [x radius=4.2,y radius=2.15];
  \clip (7.7,3.4) ellipse [x radius=3.8,y radius=2];
  \draw[eulerPT,line width=.9pt] (8,4) circle (3);
\end{scope}
\begin{scope}
  \clip (8,4) circle (3);
  \clip (7.7,3.4) ellipse [x radius=3.8,y radius=2];
  \draw[eulerPT,line width=.9pt] (8,4) ellipse [x radius=4.2,y radius=2.15];
\end{scope}
\begin{scope}
  \clip (8,4) circle (3);
  \clip (8,4) ellipse [x radius=4.2,y radius=2.15];
  \clip (7.7,3.4) ellipse [x radius=3.8,y radius=2];
  \path[draw=eulerPTO,fill=eulerPTO,fill opacity=.075,line width=.9pt] (7.7,4.6) ellipse [x radius=3.8,y radius=2];
\end{scope}
\begin{scope}
  \clip (8,4) ellipse [x radius=4.2,y radius=2.15];
  \clip (7.7,3.4) ellipse [x radius=3.8,y radius=2];
  \clip (7.7,4.6) ellipse [x radius=3.8,y radius=2];
  \draw[eulerPTO,line width=.9pt] (8,4) circle (3);
\end{scope}
\begin{scope}
  \clip (8,4) circle (3);
  \clip (7.7,3.4) ellipse [x radius=3.8,y radius=2];
  \clip (7.7,4.6) ellipse [x radius=3.8,y radius=2];
  \draw[eulerPTO,line width=.9pt] (8,4) ellipse [x radius=4.2,y radius=2.15];
\end{scope}
\begin{scope}
  \clip (8,4) circle (3);
  \clip (8,4) ellipse [x radius=4.2,y radius=2.15];
  \clip (7.7,4.6) ellipse [x radius=3.8,y radius=2];
  \draw[eulerPTO,line width=.9pt] (7.7,3.4) ellipse [x radius=3.8,y radius=2];
\end{scope}
\path[draw=eulerJO,fill=eulerJO,fill opacity=.035,dashed,line width=.8pt] (6,4) circle (2.3);
\path[draw=eulerH,fill=eulerH,fill opacity=.09,line width=.8pt] (5.5,4.4) circle (1.2);
\begin{scope}
  \clip (5.5,4.4) circle (1.2);
  \clip (8,4) circle (3);
  \clip (8,4) ellipse [x radius=4.2,y radius=2.15];
  \clip (7.7,3.4) ellipse [x radius=3.8,y radius=2];
  \path[fill=eulerSR,fill opacity=.22] (7.7,4.6) ellipse [x radius=3.8,y radius=2];
\end{scope}
\path[draw=eulerSR,fill=eulerSR,fill opacity=.5,line width=.7pt] (5.8,4.2) circle (0.5);
\node at (3.35,4) {$\mathcal J$};
\node at (9.5,6) {$\EE$};
\node at (4.54,2.79) {$\JO$};
\node at (4.7,4.4) {$\HH$};
\node at (9.5,2.4) {$\PP$};
\node at (10,4.) {$\PTO$};
\node[font=\small] at (5.8,4.2) {$\RSym$};
\node[anchor=north west,align=left,text width=3.1cm,font=\small,fill=white,inner sep=5pt] at (11.3,6) {$\loc{0110|.}=\EE\cap\mathcal J$\\[3pt]$\loc{0120|.}=\EE\cap\JO$\\[3pt]$\loc{0210|.}=\PP\cap\mathcal J$\\[3pt]$\loc{0220|.}=\PP\cap\JO$\\[3pt]$\loc{0310|.}=\PTO\cap\mathcal J$\\[3pt]$\loc{0320|.}=\PTO\cap\JO$\\[3pt]$\loc{5100|.}=\HH\cap\EE$\\[3pt]$\loc{5300|.}=\HH\cap\PTO$};
\end{tikzpicture}
\caption{Real conjugation and adjoint branches for $n\geq8$. The extension of $\EE$ beyond PT inside $\HH$ is now visible: the gray cap is $\cset{5100|.}\setminus \cset{5300|.}$, while $\HH\cap\PP=\HH\cap\PTO$ remains the green cap. This additional endpoint region is certified by \cref{ex:ER-H-eight}; the upper branch intersections retain the tests and witnesses in \cref{sec:branch-pair-E-J}.}
\label{fig:Euler-ER-adjoint-high}
\end{figure}

\FloatBarrier

\paragraph{Refinements of the projected adjoint columns.}
For $n\geq2$ the displayed classes satisfy
\[
 \begin{gathered}
 \HH\cap\EE\subsetneq\EE\cap\JO\subsetneq\EE\cap\mathcal J,\\
 \HH\cap\PTO\subsetneq\PP\cap\JO\subsetneq\PP\cap\mathcal J,\\
 \HH\cap\PTO\subsetneq\PTO\cap\JO\subsetneq\PTO\cap\mathcal J,\\
 \PTO\cap\mathcal J\subsetneq\PP\cap\mathcal J\subsetneq\EE\cap\mathcal J,\\
 \PTO\cap\JO\subsetneq\PP\cap\JO\subsetneq\EE\cap\JO.
 \end{gathered}
\]
For the first three chains, $\wmat{433B|B}$ supplies the non-Hermitian orthogonal
adjoint point, while $\wmat{331B|S}$ has orthogonal parity $\sigma_x$
but no real orthogonal adjoint intertwiner. For the last two chains,
$\wmat{323S|S}$ in \eqref{eq:PT-versus-orthogonal-witness} has real parity
and a real orthogonal adjoint witness but no orthogonal parity.
The negative-square example $\wmat{013B|B}$ in \eqref{eq:JO-included-nonreal}
is in $\EE\cap\JO$ but has no real involutory parity.
The symmetric adjoint refinement omitted from the diagram obeys
the same strict comparisons. For each
$\mathcal X\in\{\EE,\PP,\PTO\}$ one has
\[
 \HH\cap\mathcal X\subsetneq\JS\cap\mathcal X
 \subsetneq\JO\cap\mathcal X.
\]
Indeed $\wmat{433B|B}\in\PTO\cap\JS$ is non-Hermitian and
$\wmat{432B|B}\in\PTO\cap(\JO\setminus\JS)$ by the
\hyperref[ex:aux-L2]{$L_2$ example}. The last two chains above
also hold with $\JS$ because $\sigma_x$ implements the adjoint
relation for both $\wmat{323S|S}$ and $\wmat{013B|B}$ in
\eqref{eq:PT-versus-orthogonal-witness} and
\eqref{eq:JO-included-nonreal}. Disjoint real scalar extensions preserve
these separations.

\paragraph{Which top-level containments depend on dimension?}
At $n=2$, $\cset{0110|.}=\EE$ because $\mathcal J=\GG$. The same
argument applies to $\PP$ and $\PTO$ in \cref{fig:Euler-two-adjoint-PT}.
From $n=3$, $\EE$ and $\mathcal J$ are incomparable:
$\wmat{330B|-}\in\PTO\setminus\mathcal J$, whereas
$\wmat{003S|S}\in\JO\setminus\EE$. For the latter statement,
$\wmat{003S|S}\sigma_x=\sigma_x(\wmat{003S|S})^\dagger$ directly supplies the real
orthogonal adjoint witness, while its real conjugation
intertwiners are singular. The same $\wmat{003S|S}$ and
$\wmat{331B|S}\in\PTO\setminus\JO$ already make $\EE$ and $\JO$
incomparable at $n=2$. These witnesses persist in larger sizes.
The PT refinement is also incomparable with $\JO$ for every
$n\geq2$. Indeed $B\sigma_x=\sigma_xB^*$ for the matrix
$B\in\mathcal J\setminus\JO$ in \eqref{eq:JO-excluded-real-spectrum},
so $B\in\PP\setminus\JO$. In the other direction,
$\wmat{013B|B}\in\JO\setminus\PP$: its real conjugation
intertwiners are precisely $bJ_0$, whose squares are $-b^2I$,
as proved in \cref{ex:negative-square}.

\paragraph{A real-adjoint witness without real conjugation symmetry.}
For an explicit alternative exclusion witness, set
\begin{equation}
 \wmat[2]{003S|S}=\begin{pmatrix}1&1+\mathrm{i}\\-1+\mathrm{i}&-1\end{pmatrix},
 \quad X_0=\begin{pmatrix}1&1\\-1&-1\end{pmatrix},\quad
 Y=\begin{pmatrix}0&1\\1&0\end{pmatrix}.
 \label{eq:ER-JO-exclusion}
\end{equation}
It has $(\wmat[2]{003S|S})^2=-I$ and $\wmat[2]{003S|S}\sigma_z=\sigma_z(\wmat[2]{003S|S})^\dagger$,
so is in $\JO$. Since $X_0^2=0$ and $X_0\ne0$, its real
commutant is $aI+bX_0$. Anticommutation with $Y$ forces $a=0$,
leaving only singular intertwiners. Hence $\wmat[2]{003S|S}\notin\EE$.
Disjoint real scalar extensions preserve these exclusions.

\paragraph{The Hermitian and real-symmetric endpoints.}
Every Hermitian matrix satisfies the adjoint tests. Reading the
$\HH$ column down the three real-conjugation rows gives
$\HH\cap\EE$, $\HH\cap\PTO$, $\HH\cap\PTO$.
The first two entries coincide through dimension seven and separate
from dimension eight, as in \cref{sec:branch-pair-R-E}.
The last two agree in every dimension by \cref{lem:polar-parity}.
Nevertheless $\RSym\subsetneq (\HH\cap\PTO)$ for every $n\geq2$.
None of the upper cells has an implicit real-spectrum restriction:
$\wmat{013B|B}$ and $\wmat{033B|B}$ have nonreal eigenvalues. Nor do the two branch
witnesses force antiunitarity: $\wmat{3230|-}$ in
\eqref{eq:junction-signed-W4} lies even in
$\QQ\cap\PP\cap\JO$ while failing $\UA$.
The shared spectral subregions are developed in
\cref{sec:ER-shared-regions}, and the branch Euler views in
\cref{fig:Euler-adjoint-PT,fig:Euler-ER-adjoint-high}.

\paragraph{Signed adjoint sectors outside the antiunitary branch.}
The following certificates distinguish both the absence and presence
of real conjugation symmetry inside the adjoint branch.
Their size-four lower bound is \cref{lem:junction-pair-triple-lower-bounds}.

\begin{lemma}[The three size-four adjoint witnesses]
\label{lem:junction-pairs-size-four}
The matrices $\wmat{3030|-}$, $\wmat{3230|-}$, and
$\wmat{0230|-}$ realize $\pcode{1010|.}$, $\pcode{1110|.}$, and
$\pcode{0110|.}$, respectively, in dimension four.
\end{lemma}
\begin{proof}
\emph{The $\pcode{1010|.}$ pair-only sector.}
Set
\begin{equation}
 \begin{gathered}\wmat{3030|-}=D+\frac{\mathrm i}{10}G_4,\\
 D=\diag(1,2,3,4),\quad \eta=\diag(1,1,-1,-1),\qquad
 G_4=\begin{pmatrix}0&0&1&1\\0&0&1&\mathrm i\\
 1&1&0&0\\1&-\mathrm i&0&0\end{pmatrix}.
 \end{gathered}\label{eq:UA-J-separation-four}
\end{equation}
We have $(\wmat{3030|-})^\dagger\eta=\eta \wmat{3030|-}$.
Since $\eta=\eta^{\mathsf T}=\eta^{-1}$ is real, this also gives
$\wmat{3030|-}\eta=\eta(\wmat{3030|-})^\dagger$ and hence
$\wmat{3030|-}\in\JS\subseteq\JO\subseteq\mathcal J$.
The four Gershgorin disks
have real centers $1,2,3,4$ and radius $1/5$, and are disjoint.
Each has one eigenvalue. The real characteristic polynomial implied by the metric equation forces that eigenvalue to be real, since its conjugate
would have to lie in the same disk. The eigenvalues are simple,
so $\wmat{3030|-}\in\QQ$.

An antiunitary coefficient must commute with the simple real
Hermitian part $D$, hence be diagonal unitary. The three real
couplings $13,14,23$ force $d_1=-d_3=-d_4=d_2$; the imaginary
coupling $24$ instead requires $d_2=d_4$. This is impossible.
Thus $\wmat{3030|-}\in(\JS\cap\QQ)\setminus\UA$.
To complete its pair-only certificate by excluding $\EE$,
write $X=\operatorname{Re}\wmat{3030|-}$, $Y=\operatorname{Im}\wmat{3030|-}$ and suppose
$SX=XS$, $SY=-YS$ with $S$ real. The real matrix $X$ has singleton
blocks $1,3$ on coordinates $1,3$ and the block
$\left(\begin{smallmatrix}2&-1/10\\1/10&4\end{smallmatrix}\right)$
on coordinates $2,4$, with pairwise disjoint block spectra.
Thus $S$ preserves these blocks. The $(1,2)$ entry of $SY+YS=0$
forces $s_{42}=0$; commutation with the $2,4$ block then gives
$s_{24}=0$ and $s_{22}=s_{44}=a$.
The nonzero $13,14,23$ entries of $Y$ give respectively
$s_{11}+s_{33}=0$, $s_{11}+a=0$, $s_{33}+a=0$.
Hence $S=0$, excluding every real invertible witness.

\emph{A common construction for $\pcode{1110|.}$ and $\pcode{0110|.}$.}
For the triple-only $\pcode{1110|.}$ sector, set
\begin{equation}
 \begin{gathered}
 R_0=\begin{pmatrix}20&0&4&0\\0&40&0&2\\-4&0&60&0\\0&-2&0&80\end{pmatrix},\qquad
 Y_0=\begin{pmatrix}0&3&0&1\\-3&0&1&0\\0&1&0&3\\1&0&-3&0\end{pmatrix},\\
 V=I+\tfrac14(E_{11}+E_{44})+\tfrac34(E_{14}+E_{41}),\qquad
 \wmat{3230|-}=V(R_0+\mathrm iY_0)V^{-1},\\
 \eta=\diag(1,1,-1,-1),\quad \mathcal P_0=\diag(1,-1,1,-1),\quad
 \mathcal P=V\mathcal P_0V^{-1}.
 \end{gathered}
 \label{eq:junction-signed-W4}
\end{equation}
Here $E_{jk}$ is a matrix unit. Direct multiplication gives
$V^{\mathsf T}\eta V=\eta$,
$(R_0+\mathrm iY_0)^\dagger\eta=\eta(R_0+\mathrm iY_0)$,
$[R_0,\mathcal P_0]=0$, and $\{Y_0,\mathcal P_0\}=0$. Therefore
\[
 \wmat{3230|-}\eta=\eta (\wmat{3230|-})^\dagger,\qquad
 \wmat{3230|-}\mathcal P=\mathcal P (\wmat{3230|-})^*,\qquad
 \mathcal P^2=I,
\]
with real $\mathcal P$ and real orthogonal $\eta$. Hence
$\wmat{3230|-}\in\PP\cap\JO\subseteq\EE\cap\mathcal J$.
The four Gershgorin disks of $R_0+\mathrm iY_0$ have centers
$20,40,60,80$ and radii $8,6,8,6$. They are disjoint.
The characteristic polynomial is real by pseudo-Hermiticity, so
each singleton disk contains a real eigenvalue; the spectrum is
simple and real. Thus $\wmat{3230|-}\in\QQ\subseteq\RR$.
However, exact rational multiplication gives
\begin{equation}
 \operatorname{Im}\tr\!\left((\wmat{3230|-})^3(\wmat{3230|-})^\dagger
                         \wmat{3230|-}((\wmat{3230|-})^\dagger)^2\right)
 =-\frac{2738247525}{4}\ne0.
 \label{eq:junction-signed-W4-trace}
\end{equation}
The trace-word necessity in \eqref{eq:UA-trace} therefore excludes
$\UA$. This supplies the stated $\pcode{1110|.}$ triple-only witness.
The same sector contains the defective $B_{15}$ of
\eqref{eq:optimal-N}, with code $\wcode{2230|-}$ in place of
$\wcode{3230|-}$.

For the pair-only $\pcode{0110|.}$ sector, retain $V,Y_0,\eta,\mathcal P_0$ from
\eqref{eq:junction-signed-W4} and replace $R_0$ by
\begin{equation}
 R_1=\begin{pmatrix}2&0&4&0\\0&4&0&2\\-4&0&6&0\\0&-2&0&8\end{pmatrix},
 \qquad \wmat{0230|-}=V(R_1+\mathrm iY_0)V^{-1}.
 \label{eq:junction-minimal-M4}
\end{equation}
Only the real diagonal has changed. The same identities give
$\wmat{0230|-}\eta=\eta (\wmat{0230|-})^\dagger$ and
$\wmat{0230|-}(V\mathcal P_0V^{-1})=(V\mathcal P_0V^{-1})(\wmat{0230|-})^*$, with real involutory
parity $V\mathcal P_0V^{-1}$. Hence $\wmat{0230|-}\in\PP\cap\JO\subseteq\EE\cap\mathcal J$.
Exact rational multiplication gives
\begin{equation}
 \begin{gathered}
 \chi_{\wmat{0230|-}}(t)=((t-2)^2+8)((t-8)^2+4),\\
 \operatorname{Im}\tr\!\left((\wmat{0230|-})^3(\wmat{0230|-})^\dagger
                         \wmat{0230|-}((\wmat{0230|-})^\dagger)^2\right)=525690\ne0.
 \end{gathered}
 \label{eq:junction-minimal-M4-certificates}
\end{equation}
The spectrum $2\pm2\sqrt2\mathrm i,8\pm2\mathrm i$ excludes $\RR$,
and the trace word excludes $\UA$. This proves the $\pcode{0110|.}$ row at four.

\end{proof}

\paragraph{The shared-adjoint gaps already occur at six.}
The original $\wmat{310B|-},\wmat{210B|-}$ do not themselves
settle the adjoint question. In fact they are outside $\mathcal J$:
for $w(A,A^\dagger)=A^2A^\dagger A(A^\dagger)^2$, exact calculation gives
\begin{equation}
 \tr w(A,A^\dagger)-\tr w(A^\dagger,A)
 =\begin{cases}-360,&A=\wmat{310B|-},\\-24608,&A=\wmat{210B|-}.
 \end{cases}
\label{eq:ER-six-adjoint-exclusion}\end{equation}
This violates \eqref{eq:search-J-trace}. The following construction
supplies different witnesses with a real symmetric orthogonal
adjoint coefficient.

\begin{proposition}[Sharp six-dimensional threshold for the shared-adjoint gaps]
\label{prop:ER-shared-six-sharp}
For each $\mathcal A\in\{\mathcal J,\JO,\JS\}$ and
$\mathcal L\in\{\QQ,\RR\}$, the inclusion
\[
 \mathcal L\cap\PP\cap\mathcal A
 \subseteq \mathcal L\cap\EE\cap\mathcal A
\]
is an equality through size five and strict from size six.
Already at size six the difference for $\mathcal L=\RR$ contains
both diagonalizable and defective matrices, even in the smallest
adjoint class. Explicitly, both sets
\begin{equation}
 (\EE\cap\QQ\cap\JS)\setminus\PP,\qquad
 (\EE\cap\RR\cap\JS)\setminus(\QQ\cup\PP)
 \label{eq:ER-shared-six-sharp}
\end{equation}
have minimum size six.
\end{proposition}
\noindent\emph{Lower bound.}
For $n\leq5$, \cref{cor:ER-real-collapse} gives
$\mathcal L\cap\EE=\mathcal L\cap\PP$ for both choices of
$\mathcal L$. Intersecting with each $\mathcal A$ proves all six
equalities and excludes both sets in \eqref{eq:ER-shared-six-sharp}.

The following common construction attains the lower bound six in
both spectral types while retaining the adjoint symmetry. The final
proof combines this certificate with extension.

\begin{lemma}[Two six-dimensional shared-adjoint certificates]
\label{lem:ER-shared-six-certificates}
The matrices $\wmat{313B|B}$ and $\wmat{213B|B}$ defined below belong,
respectively, to
$(\EE\cap\QQ\cap\JS)\setminus\PP$ and
$(\EE\cap\RR\cap\JS)\setminus(\QQ\cup\PP)$.
\end{lemma}
\begin{proof}
\emph{Construction.} Let
\begin{equation}
 \begin{gathered}
 J=\begin{pmatrix}0&I_3\\-I_3&0\end{pmatrix},\qquad
 \eta_6=\diag(I_3,-I_3),\qquad C_0=\diag(0,1,2),\\
 \Omega_3=\begin{pmatrix}0&1&1\\-1&0&1\\-1&-1&0\end{pmatrix},\qquad
 L=\frac14\begin{pmatrix}\mathrm i C_0&\Omega_3\\-\Omega_3&-\mathrm i C_0\end{pmatrix},\qquad
 V=(I+L)(I-L)^{-1}.
 \end{gathered}
 \label{eq:ER-shared-Cayley}
\end{equation}
Direct calculation gives
\begin{equation}
 \begin{gathered}
 LJ=JL^*,\quad L^\dagger\eta_6+\eta_6L=0,\quad
 \det(I\pm L)=3833/4096,\\
 VJ=JV^*,\qquad V^\dagger\eta_6V=\eta_6.
 \end{gathered}
 \label{eq:ER-shared-Cayley-identities}
\end{equation}
Choose the two initial matrices
\begin{equation}
 \begin{gathered}
 D_{\mathrm q}=\diag(0,1,2,0,1,2),\qquad
 D_{\mathrm d}=\begin{pmatrix}C_1&E_1\\-E_1&C_1\end{pmatrix},\\
 C_1=\diag(1,-1,2),\qquad
 E_1=\begin{pmatrix}0&1&0\\1&0&0\\0&0&0\end{pmatrix},\qquad
 B_{6,\alpha}=VD_\alpha V^{-1},\quad \alpha\in\{\mathrm q,\mathrm d\}.
 \end{gathered}
 \label{eq:ER-shared-six-witnesses}
\end{equation}
We identify $B_{6,\mathrm q}=\wmat{313B|B}$ and
$B_{6,\mathrm d}=\wmat{213B|B}$.

\emph{Positive memberships.}
Both $D_\alpha J=JD_\alpha^*$ and
$D_\alpha^\dagger\eta_6=\eta_6D_\alpha$ hold. Consequently
\begin{equation}
 B_{6,\alpha}J=JB_{6,\alpha}^*,\qquad
 B_{6,\alpha}^\dagger\eta_6=\eta_6B_{6,\alpha},\qquad
 \eta_6^2=I=\eta_6\eta_6^{\mathsf T}.
 \label{eq:ER-shared-two-structures}
\end{equation}
Thus $J$ is a real conjugation witness. Multiplying the adjoint
identity on both sides by $\eta_6$ gives
$B_{6,\alpha}\eta_6=\eta_6 B_{6,\alpha}^\dagger$. Since $\eta_6$
is real symmetric and orthogonal, it witnesses $\JS$ for both
matrices. The PT condition requires a separate conjugation test.
Similarity gives the characteristic and minimal polynomials
\begin{center}\small
\begin{tabular}{@{}lll@{}}
\toprule Matrix & Characteristic polynomial & Minimal polynomial\\\midrule
$\wmat{313B|B}$ & $t^2(t-1)^2(t-2)^2$ & $t(t-1)(t-2)$\\
$\wmat{213B|B}$ & $t^4(t-2)^2$ & $t^2(t-2)$\\\bottomrule
\end{tabular}
\end{center}
This proves the respective quasi-Hermitian and defective real-spectrum
claims without numerical root calculations.

\emph{PT exclusion.}
It remains to exclude every possible real involutory witness.
Writing $B_{6,\alpha}=X_\alpha+\mathrm iY_\alpha$, exact elimination gives
\begin{equation}
 \{S\in M_6(\R):[X_\alpha,S]=0,\ Y_\alpha S=-SY_\alpha\}
 =\R J\quad(\alpha=\mathrm q,\mathrm d).
 \label{eq:ER-shared-six-full-kernel}
\end{equation}
For a reproducible finite certificate, form the $72\times36$ matrix
in \eqref{eq:ER-six-linear-certificate} using these $X_\alpha,Y_\alpha$.
Their common denominators are $3833$ and $3833^2=14691889$,
respectively. After clearing that denominator, each integer coefficient
matrix has rank $35$ already modulo $101$, hence rank at least $35$
over $\mathbb Q$. The nonzero exact kernel vector $\vect J$ proves rank
at most $35$, establishing the displayed full kernel over $\R$.
Every candidate therefore has square $-b^2I$ and cannot be an involution.
\end{proof}

\begin{proof}[Completion of the proof of \cref{prop:ER-shared-six-sharp}]
\emph{Attainment of the lower bound.}
By \cref{lem:ER-shared-six-certificates}, both regions in
\eqref{eq:ER-shared-six-sharp} occur at size six.
Since $\JS\subseteq\JO\subseteq\mathcal J$ and $\QQ\subseteq\RR$,
the first witness proves all six strict inclusions. The second
realizes the defective part of the difference for $\mathcal L=\RR$
in each of the three adjoint classes.

\emph{Extension.}
Adjoining disjoint real scalar blocks extends either witness to
every $n\geq7$. Extending $\eta_6$ by $I$ preserves a symmetric
orthogonal adjoint coefficient, and extending $J$ by $I$ preserves
the real conjugation symmetry.
The Sylvester equations force any real parity to restrict to one on
the six-dimensional block, which is impossible.
\end{proof}

\paragraph{Comparing the thresholds.}
The Hermitian example and disjoint real scalar extensions give
$(\HH\cap\PTO)\subsetneq (\HH\cap\EE)$ exactly for $n\geq8$, by
\cref{thm:ER-H-seven-collapse}. Its real eigenvalues have the
negative-square paired degeneracy. The non-Hermitian shared-adjoint
witnesses $B_{6,\alpha}$ separate all six triples from their
PT-filtered parts already at six. In the next table $\mathcal A$
ranges over $\mathcal J,\JO,\JS$ independently in each row.
\begin{center}\small
\begin{tabularx}{\linewidth}{@{}lcc>{\raggedright\arraybackslash}X@{}}
\toprule Extra region & Empty & Nonempty & First witness\\\midrule
$(\EE\cap\QQ)\setminus\PP$ & $n\leq5$ & $n\geq6$ & $\wmat{310B|-}$\\
$(\EE\cap\RR)\setminus(\QQ\cup\PP)$ & $n\leq5$ & $n\geq6$ & $\wmat{210B|-}$\\
$(\EE\cap\QQ\cap\mathcal A)\setminus\PP$ & $n\leq5$ & $n\geq6$ & $\wmat{313B|B}$\\
$(\EE\cap\RR\cap\mathcal A)\setminus\PP$ & $n\leq5$ & $n\geq6$ & $\wmat{313B|B}$ and, for the defective part, $\wmat{213B|B}$\\
$\loc{5100|.}\setminus \loc{5300|.}$ & $n\leq7$ & $n\geq8$ & $\wmat{513B|B}$\\\bottomrule
\end{tabularx}
\end{center}
The hierarchy explains why the Hermitian witness also separates the
shared-adjoint regions, but it does not determine their minimal dimension.
The six-level construction establishes their smaller threshold directly.

\paragraph{The four PT-filtered triples in the projected grid.}
\label{sec:intersection-shared-regions}
For the five classes $\RR,\QQ,\PP,\mathcal J,\JO$, all higher
overlaps reduce to the pair intersections or the following four
additional triple intersections:
\begin{equation}
 \begin{aligned}
 \cset{3210|.}&=\QQ\cap\PP\cap\mathcal J,\\
 \cset{3220|.}&=\QQ\cap\PP\cap\JO,\\
 \cset{1210|.}&=\RR\cap\PP\cap\mathcal J,\\
 \cset{1220|.}&=\RR\cap\PP\cap\JO.
 \end{aligned}
 \label{eq:eight-four-triples}
\end{equation}
For example, $\cset{3200|.}\cap\cset{3010|.}=\cset{3210|.}$ and
$\cset{1200|.}\cap\cset{1020|.}=\cset{1220|.}$.
The table groups these selectors by $(s,e)$, $(s,j)$ and $(e,j)$.
Within each group the row class comes first and then the column
class, each from larger to smaller. Since only chain coordinates
occur here, each cell is determined by the coordinatewise maximum
of its row and column codes. Explicitly,
$\mathcal A[\alpha]\cap\mathcal A[\beta]
=\mathcal A[\max(\alpha,\beta)]$.
For example, $\max(\loc{1200|.},\loc{1020|.})=\loc{1220|.}$.
The plain entries below denote the selected sets.
\begin{center}\small
\begin{tabular}{@{}lcc@{\quad}cccc@{\quad}cc@{}}
\toprule
 & \multicolumn{2}{c}{$(s,e)$}
 & \multicolumn{4}{c}{$(s,j)$}
 & \multicolumn{2}{c}{$(e,j)$}\\
\cmidrule(lr){2-3}\cmidrule(lr){4-7}\cmidrule(lr){8-9}
$\cap$ & $\loc{1200|.}$ & $\loc{3200|.}$ & $\loc{1010|.}$ & $\loc{1020|.}$ & $\loc{3010|.}$ & $\loc{3020|.}$ & $\loc{0210|.}$ & $\loc{0220|.}$\\\midrule
$\loc{1200|.}$ & $\loc{1200|.}$ & $\loc{3200|.}$ & $\loc{1210|.}$ & $\loc{1220|.}$ & $\loc{3210|.}$ & $\loc{3220|.}$ & $\loc{1210|.}$ & $\loc{1220|.}$\\
$\loc{3200|.}$ & $\loc{3200|.}$ & $\loc{3200|.}$ & $\loc{3210|.}$ & $\loc{3220|.}$ & $\loc{3210|.}$ & $\loc{3220|.}$ & $\loc{3210|.}$ & $\loc{3220|.}$\\
\midrule
$\loc{1010|.}$ & $\loc{1210|.}$ & $\loc{3210|.}$ & $\loc{1010|.}$ & $\loc{1020|.}$ & $\loc{3010|.}$ & $\loc{3020|.}$ & $\loc{1210|.}$ & $\loc{1220|.}$\\
$\loc{1020|.}$ & $\loc{1220|.}$ & $\loc{3220|.}$ & $\loc{1020|.}$ & $\loc{1020|.}$ & $\loc{3020|.}$ & $\loc{3020|.}$ & $\loc{1220|.}$ & $\loc{1220|.}$\\
$\loc{3010|.}$ & $\loc{3210|.}$ & $\loc{3210|.}$ & $\loc{3010|.}$ & $\loc{3020|.}$ & $\loc{3010|.}$ & $\loc{3020|.}$ & $\loc{3210|.}$ & $\loc{3220|.}$\\
$\loc{3020|.}$ & $\loc{3220|.}$ & $\loc{3220|.}$ & $\loc{3020|.}$ & $\loc{3020|.}$ & $\loc{3020|.}$ & $\loc{3020|.}$ & $\loc{3220|.}$ & $\loc{3220|.}$\\
\midrule
$\loc{0210|.}$ & $\loc{1210|.}$ & $\loc{3210|.}$ & $\loc{1210|.}$ & $\loc{1220|.}$ & $\loc{3210|.}$ & $\loc{3220|.}$ & $\loc{0210|.}$ & $\loc{0220|.}$\\
$\loc{0220|.}$ & $\loc{1220|.}$ & $\loc{3220|.}$ & $\loc{1220|.}$ & $\loc{1220|.}$ & $\loc{3220|.}$ & $\loc{3220|.}$ & $\loc{0220|.}$ & $\loc{0220|.}$\\
\bottomrule
\end{tabular}
\end{center}
In class notation, this rule removes $\RR$ whenever $\QQ$ occurs
and $\mathcal J$ whenever $\JO$ occurs. It applies to any number of
factors, so repeated coordinatewise maxima determine all higher
shared intersections. The common intersection of all five classes is
\begin{equation}
 \boxed{\PP\cap\QQ\cap\RR\cap\mathcal J\cap\JO=(\QQ\cap\PP\cap\JO).}
 \label{eq:eight-common-core}
\end{equation}
It contains $\wmat{433B|B}$, its extensions by real scalars, and the repeated
semisimple example $\wmat[2]{333B|B}$. All pair and triple intersections here
are consequently nonempty.

For $n\geq2$, the four triple intersections obey the strict diamond
\begin{equation}
 \begin{gathered}
 \QQ\cap\PP\cap\JO\subsetneq\QQ\cap\PP\cap\mathcal J
                         \subsetneq\RR\cap\PP\cap\mathcal J,\\
 \QQ\cap\PP\cap\JO\subsetneq\RR\cap\PP\cap\JO
                         \subsetneq\RR\cap\PP\cap\mathcal J.
 \end{gathered}
 \label{eq:eight-triple-diamond}
\end{equation}
with neither containment between $\QQ\cap\PP\cap\mathcal J$ and $\RR\cap\PP\cap\JO$. The witnesses
are $\wmat{331B|S}$ for $(\QQ\cap\PP\cap\mathcal J)\setminus (\QQ\cap\PP\cap\JO)$ and
$(\RR\cap\PP\cap\mathcal J)\setminus (\RR\cap\PP\cap\JO)$, and $\wmat{233B|B}$ for
$(\RR\cap\PP\cap\JO)\setminus (\QQ\cap\PP\cap\JO)$ and $(\RR\cap\PP\cap\mathcal J)\setminus (\QQ\cap\PP\cap\mathcal J)$; use disjoint real
scalar extensions when $n>2$.

\paragraph{The size-two reductions across three branches.}
\label{sec:Euler-two-views}
At size two the following identities and inclusions link the three branches.
\begin{equation}
 \US=\UA=\mathcal J=\GG=\CC,\qquad
 \QQ\subseteq\PP,\qquad \HH\subseteq\PTO,
 \qquad \RR\cap\JO\subseteq\PP.
 \label{eq:Euler-two-reductions}
\end{equation}
The first identity follows from
\cref{sec:two-adjoint-local,prop:UA-position}.
For the parity statements use \cref{lem:two-nesting-inclusions},
\eqref{eq:PT-orthogonal-two-test}, the polar-decomposition
identity and \eqref{eq:intersections-two-JO-in-P}.
Consequently
\begin{equation}
 \begin{aligned}
 \QQ\cap\mathcal J&=\QQ,& \RR\cap\mathcal J&=\RR,& \QQ\cap\PP&=\QQ,\\
 \HH\cap\PTO&=\HH,& \PP\cap\mathcal J&=\PP,& \PTO\cap\mathcal J&=\PTO.
 \end{aligned}
 \label{eq:Euler-two-label-reductions}
\end{equation}
\Cref{fig:Euler-two-spectral-PT,fig:Euler-two-spectral-adjoint,fig:Euler-two-adjoint-PT}
show these identifications. In particular, the last inclusion in
\eqref{eq:Euler-two-reductions} gives
$\RR\cap\JO\cap\PP=\RR\cap\JO$. Thus each of the four triples
reduces to a pair intersection at size two.
\begin{equation}
 \begin{aligned}
 \cset{3210|.}&=\QQ=\cset{3200|.}=\cset{3010|.},\\
 \cset{3220|.}&=\cset{3020|.},\\
 \cset{1210|.}&=\cset{1200|.},\qquad \cset{1220|.}=\cset{1020|.}.
 \end{aligned}
 \label{eq:eight-two-triple-collapse}
\end{equation}
These identifications account for the four triples in the
size-two count of \cref{sec:five-class-reductions}.

\paragraph{Shared spectral and adjoint regions inside the real-conjugate-symmetric class.}
\label{sec:ER-shared-regions}
Restrict the $\RR,\QQ$ rows and $\mathcal J,\JO$ columns of
the $(s,j)$ grid to $\EE$. The four resulting triples are
\begin{equation}
 \begin{aligned}
 \cset{3110|.}&=\QQ\cap\EE\cap\mathcal J,\\
 \cset{3120|.}&=\QQ\cap\EE\cap\JO,\\
 \cset{1110|.}&=\RR\cap\EE\cap\mathcal J,\\
 \cset{1120|.}&=\RR\cap\EE\cap\JO.
 \end{aligned}
 \label{eq:ER-four-shared-regions}
\end{equation}
Their exact certificates are respectively
$\mathsf E\land\mathsf L\land\mathsf D\land\mathsf J$,
$\mathsf E\land\mathsf L\land\mathsf D\land\mathsf O$,
$\mathsf E\land\mathsf L\land\mathsf J$, and
$\mathsf E\land\mathsf L\land\mathsf O$.
Because $\mathsf E$ already implies membership in $\CC$, the
remaining spectral requirements are the Hermite and, where applicable,
diagonalizability tests.

For every $n\geq2$ they form a strict diamond:
\begin{equation}
 \begin{gathered}
 \cset{3120|.}=\cset{3110|.}\cap\cset{1120|.},\qquad
 \HH\cap\EE\subseteq\cset{3120|.},\\
 \QQ\cap\EE\cap\JO\subsetneq\QQ\cap\EE\cap\mathcal J
                         \subsetneq\RR\cap\EE\cap\mathcal J,\\
 \QQ\cap\EE\cap\JO\subsetneq\RR\cap\EE\cap\JO
                         \subsetneq\RR\cap\EE\cap\mathcal J.
 \end{gathered}
 \label{eq:ER-shared-diamond}
\end{equation}
The matrices $\wmat{331B|S}$ and $\wmat{233B|B}$ distinguish the middle sets:
the former is in $(\QQ\cap\EE\cap\mathcal J)\setminus (\RR\cap\EE\cap\JO)$, the latter in
$(\RR\cap\EE\cap\JO)\setminus (\QQ\cap\EE\cap\mathcal J)$. They also prove all four strict
inclusions, using disjoint real scalar extensions for $n>2$.
The non-Hermitian real $\wmat{433B|B}$ shows that $(\HH\cap\EE)\subsetneq (\QQ\cap\EE\cap\JO)$.

The four PT-filtered triples in
\eqref{eq:eight-four-triples} sit inside these shared regions:
\begin{equation}
 \begin{aligned}
 (\QQ\cap\EE\cap\mathcal J)\cap\PP&=(\QQ\cap\PP\cap\mathcal J),&(\QQ\cap\EE\cap\JO)\cap\PP&=(\QQ\cap\PP\cap\JO),\\
 (\RR\cap\EE\cap\mathcal J)\cap\PP&=(\RR\cap\PP\cap\mathcal J),&(\RR\cap\EE\cap\JO)\cap\PP&=(\RR\cap\PP\cap\JO).
 \end{aligned}
 \label{eq:ER-shared-PT-caps}
\end{equation}
The two additional comparisons for $\JS$ are
$\cset{3130|.}\cap\PP=\cset{3230|.}$ and
$\cset{1130|.}\cap\PP=\cset{1230|.}$.
By \cref{prop:ER-shared-six-sharp}, in all six cases intersecting
with $\PP$ leaves the set unchanged through size five. From size
six this removes $\wmat{313B|B}$ or its scalar extension in every
case. For $\RR$ it also removes the defective witness $\wmat{213B|B}$.
In contrast, $\HH\cap\EE=\HH\cap\PTO$ through dimension seven,
and the left-hand set becomes strictly larger only at eight by \cref{thm:ER-H-seven-collapse,ex:ER-H-eight}.
These are different sharp thresholds.

For example, restrict the selection to
$\CC,\GG,\RR,\QQ,\HH,\RSym,\EE,\PP,\PTO,\mathcal J,\JO,\CSym$.
Every positive intersection containing $\EE$ then reduces as follows.
If $\PP$ or $\PTO$ occurs, discard $\EE$.
If $\CSym$ occurs, replace its conjunction with $\EE$ by
$\CSym\cap\JO=(\CSym\cap\mathcal J)$. If $\RSym$ occurs, the result is $\RSym$.
If $\HH$ remains, the result is $\HH\cap\EE$ unless an already mentioned
factor gives a stronger reduction. Otherwise remove $\GG,\CC$
and retain at most one spectral factor from $\{\QQ,\RR\}$ and
one adjoint factor from $\{\JO,\mathcal J\}$.
The remaining possibilities are
\begin{equation}
 \begin{gathered}
 \EE,\quad\QQ\cap\EE,\quad\RR\cap\EE,\quad
 \EE\cap\mathcal J,\quad\EE\cap\JO,\quad\HH\cap\EE,\\
 \QQ\cap\EE\cap\mathcal J,\quad\QQ\cap\EE\cap\JO,\quad
 \RR\cap\EE\cap\mathcal J,\quad\RR\cap\EE\cap\JO.
 \end{gathered}
 \label{eq:ER-higher-reduced-labels}
\end{equation}
These ten expressions may coincide in small dimensions. For other
selections conjoin the remaining predicates of
\cref{sec:membership-algorithms} and use \cref{thm:positive-586}
to decide equality of intersections.

\FloatBarrier
\Needspace{34\baselineskip}
\paragraph{Euler projection inside $\EE$ for $n\geq3$.}
In \cref{fig:Euler-ER-shared} the frame changes from $\GG$ to
$\EE$. Restrict every contour of \cref{fig:Euler-spectral-adjoint}
to this frame, keeping $\RR,\QQ,\mathcal J,\JO$ and the common
Hermitian class. Neither PT test is imposed. The four overlaps
now represent the triples in \eqref{eq:ER-four-shared-regions}.
\begin{figure}[htbp]
\centering
\begin{tikzpicture}[x=.98cm,y=.98cm,every node/.style={text=black}]
\useasboundingbox (1,0) rectangle (15,8);
\draw[black!30,rounded corners=4pt,line width=.45pt] (1,0) rectangle (15,8);
\node[font=\large,anchor=west] at (1.8,7.3) {$\EE$};
\path[draw=eulerR,fill=eulerR,fill opacity=.055,line width=.85pt] (6,4) circle (3);
\path[draw=eulerPT,fill=eulerPT,fill opacity=.055,line width=.85pt] (8,4) circle (3);
\path[draw=eulerR,fill=eulerR,fill opacity=.035,line width=.8pt,dashed] (6,4) circle (2.3);
\path[draw=eulerPTO!65!eulerER,fill=eulerPTO!65!eulerER,fill opacity=.035,line width=.8pt,dashed] (8,4) circle (2.3);
\path[draw=eulerH,fill=eulerH,fill opacity=.09,line width=.85pt] (7,4) circle (0.85);
\node[font=\large] at (3.35,4) {$\RR$};
\node[font=\large] at (4.4,4) {$\QQ$};
\node[font=\large] at (10.65,4) {$\mathcal J$};
\node[font=\large] at (9.6,4) {$\JO$};
\node[font=\large] at (7,4) {$\HH$};
\node[anchor=north west,align=left,text width=3.1cm,font=\small,fill=white,inner sep=5pt] at (11.3,6.5) {$\loc{1100|.}=\RR\cap\EE$\\[3pt]
$\loc{3100|.}=\QQ\cap\EE$\\[3pt]
$\loc{5100|.}=\HH\cap\EE$\\[3pt]
$\loc{0110|.}=\EE\cap\mathcal J$\\[3pt]
$\loc{0120|.}=\EE\cap\JO$\\[3pt]
$\loc{1110|.}=\RR\cap\EE\cap\mathcal J$\\[3pt]
$\loc{1120|.}=\RR\cap\EE\cap\JO$\\[3pt]
$\loc{3110|.}=\QQ\cap\EE\cap\mathcal J$\\[3pt]
$\loc{3120|.}=\QQ\cap\EE\cap\JO$};
\end{tikzpicture}
\caption{Projected main-sequence and adjoint intersections inside $\EE$ for
$n\geq3$. Every class contour is restricted to the ambient $\EE$:
for example, the contour labelled $\RR$ represents $\RR\cap\EE$.
The side legend gives all intersection codes; the diagram itself
uses only class labels.
The four displayed triple intersections are those of
\eqref{eq:ER-four-shared-regions}; in particular
$\cset{3120|.}=\cset{3110|.}\cap\cset{1120|.}$ and
$\HH\cap\EE\subsetneq\cset{3120|.}$.
Through dimension five these triples equal their PT-filtered parts;
from six each gains a non-PT part witnessed by $\wcode{313B|B}$
in \cref{prop:ER-shared-six-sharp}. The two additional triples
with $\JS$ have the same threshold and are omitted here.
The central $\HH\cap\EE$ still equals $\HH\cap\PTO$ at $n=6,7$
and gains non-PT points only from eight.
At $n=2$, $\EE\cap\mathcal J=\EE$ and $\QQ\cap\EE=\QQ$,
so the former circle collapses to the ambient frame.
The W/I ledger in \cref{sec:Euler-realizability-ledger} gives the
dimension scope; the contours do not represent connected components.}
\label{fig:Euler-ER-shared}
\end{figure}
\FloatBarrier

\paragraph{Additional signed-region witnesses in two and three dimensions.}
\label{sec:additional-local-witnesses}
Write $\wmat{330B|-}=T(1/4)$, with $T(e)$ defined in
\eqref{eq:intersections-real-triangle}.
Two additional two-level witnesses are useful:
\begin{equation}
 \begin{aligned}
 \widetilde G(t)&=\begin{pmatrix}
 \mathrm it&6-8\mathrm i\\3/2+2\mathrm i&-\mathrm it
 \end{pmatrix}
 =\diag(2,1)G(t)\diag(2,1)^{-1},\\
 \wmat{011S|S}&=\begin{pmatrix}-1+\mathrm i&2-2\mathrm i\\-1&1-\mathrm i\end{pmatrix}
 =\begin{pmatrix}1&1\\0&1\end{pmatrix}
 \wmat{013B|B}\begin{pmatrix}1&-1\\0&1\end{pmatrix}.
 \end{aligned}
 \label{eq:ledger-two-witnesses}
\end{equation}
For $t=3,5,6$, $\widetilde G(t)$ lies in
$\PP\cap(\mathcal J\setminus\JO)$ and outside $\PTO$.
Real similarity preserves its PT witness and its spectrum;
$\mathcal J=\GG$ in dimension two. Its Pauli vectors are
$\bm h=(15/4,5,0)$, $\bm g=(-3,9/4,t)$, which fail both
\eqref{eq:intersections-two-JO-Pauli} and
\eqref{eq:PT-orthogonal-two-test}. The three values of $t$ give
quasi-Hermitian, defective real, and nonreal spectra in that order.
Likewise $\wmat{011S|S}\in(\EE\setminus\PP)\cap
(\mathcal J\setminus\JO)$: real similarity preserves the first
two conditions, while its Pauli vectors
$\bm h=(1/2,1,-1)$, $\bm g=(-1,3/2,1)$ exclude $\JO$.

To realize two remaining three-level branch regions, put
\begin{equation}
 R_3=\begin{pmatrix}1&1&0\\0&1&1\\0&0&1\end{pmatrix},\qquad
 V_3=\diag(\mathrm i,1,1),\qquad
 \begin{cases}
 \wmat[2]{3200|-}=R_3V_3\wmat{330B|-}V_3^\dagger R_3^{-1},\\
 \wmat{0100|-}=R_3(\wmat{013B|B}\oplus2)R_3^{-1}.
 \end{cases}
 \label{eq:ledger-three-witnesses}
\end{equation}
The first belongs to $\QQ\cap\PP$ but to neither $\PTO$ nor
$\mathcal J$. Its real and imaginary parts are
\begin{equation}
 X=\begin{pmatrix}1&1&-3/4\\0&7/4&3/2\\0&-1/4&13/4\end{pmatrix},\qquad
 Y=\begin{pmatrix}1/4&0&1/4\\1/2&-1/2&1/2\\1/4&-1/4&1/4\end{pmatrix}.
 \label{eq:ledger-oblique-three-parts}
\end{equation}
A real parity is $R_3\diag(-1,1,1)R_3^{-1}$.
For a symmetric unknown $\mathcal P$, the six equations consisting of entries
$(11),(12),(13),(21),(22)$ of $X\mathcal P-\mathcal PX$ and $(11)$ of $Y\mathcal P+\mathcal PY$
have coefficient determinant $-693/512$ in the variable order
$(p_{11},p_{12},p_{13},p_{22},p_{23},p_{33})$.
Thus only $\mathcal P=0$ is possible, excluding every orthogonal parity.
For $G=(A-A^\dagger)/(2\mathrm i)$, exact multiplication gives
$\tr G^3=-237/128$. Membership in $\mathcal J$ would make $G$
unitarily similar to $-G$, contradicting this odd trace.

For the second matrix, $\spec \wmat{013B|B}=\{\mathrm i\sqrt2,-\mathrm i\sqrt2\}$
is disjoint from the added real scalar. Every parity for $\wmat{013B|B}\oplus2$
would restrict to a parity for $\wmat{013B|B}$, which does not exist; real
similarity preserves this exclusion and membership in $\EE$.
Here the real and imaginary parts are
\[
 X=\begin{pmatrix}-1&2&-2\\-1&1&1\\0&0&2\end{pmatrix},\qquad
 Y=\begin{pmatrix}1&-2&2\\0&-1&1\\0&0&0\end{pmatrix},
\]
and $\tr G^3=-9/2$ excludes
$\mathcal J$. Hence
$\wmat{0100|-}\in(\EE\setminus\PP)\setminus\mathcal J$.
The matched antiunitary spaces of both three-level matrices are zero,
as certified by full rank modulo $65537$ in
\texttt{anc/\allowbreak witness\_code\_checks.py}.
To decide the transpose digit separately, take $w=x^2y^2xy$ at
$(x,y)=(A,A^\dagger)$. In the order of \eqref{eq:ledger-three-witnesses},
direct multiplication gives
\[
 \tr w(A,A^\dagger)-\tr w^{\mathrm{rev}}(A,A^\dagger)
   =-\frac{13601}{1024}\quad\text{and}\quad -540,
\]
respectively. Both fail \eqref{eq:VT-trace}, so the full codes are
$\wcode{3200|-}$ and $\wcode{0100|-}$. The first shares its four
left digits with the triangular matrix of \eqref{eq:UA-PT-separation-three},
whose symmetric unitary transpose witness appears in
\eqref{eq:UA-PT-certificate-three}.

\paragraph{Local witness key.}
The following witnesses certify the indicated intersections and
exclusions. Their base sizes and definition links are explicit; scalar
extensions follow \cref{sec:witness-extension-rule}.
\begin{center}\small
\begin{tabularx}{\linewidth}{@{}Xcl@{}}
\toprule Signed region & \shortstack{Witness\\size} & Witness and verification\\\midrule
$(\EE\cap\JO)\setminus\PP$ & 2 & $\wmat{013B|B}$, \eqref{eq:JO-included-nonreal}\\
$\JO\setminus\EE$ & 2 & $\wmat[2]{003S|S}$, \eqref{eq:ER-JO-exclusion}\\
$\EE\setminus\mathcal J$ & 3 & $\wmat{330B|-}$, \eqref{eq:intersections-real-triangle}\\
$(\EE\cap\QQ\cap\JS)\setminus\PP$ & 6 & $\wmat{313B|B}$, \cref{prop:ER-shared-six-sharp}\\
$(\EE\cap\RR\cap\JS)\setminus(\QQ\cup\PP)$ & 6 & $\wmat{213B|B}$, same proposition\\
$(\EE\cap\HH)\setminus\PP$ & 8 & $\wmat{513B|B}$, \cref{ex:ER-H-eight}\\
\bottomrule
\end{tabularx}
\end{center}

\subsubsection{Resolving the symmetric adjoint coefficient}
\label{sec:gi-ej-full}
The $\JS$ column of the $(e,j)$ grid has entries
$\loc{0130|.},\loc{0230|.},\loc{0330|.}$ for
$\EE,\PP,\PTO$, respectively. Each refines the corresponding
$\JO$ entry by requiring a real orthogonal adjoint witness whose
square is $I$, by \cref{prop:intertwiner-asymmetry}.
The conjugation coefficient may be chosen independently.

\begin{proposition}[Exact real-conjugation and adjoint positions]
\label{prop:gi-ej-full}
Inside $\GG$ there are $1,9,13,16$ attainable pairs $(e,j)$ at
$n=1,2,3,\geq4$, respectively. In particular
\[
 \JO\setminus\JS\subseteq\PTO
       \quad\Longleftrightarrow\quad n\leq3 .
\]
All nine positive intersections of the three real-conjugation
classes with $\mathcal J,\JO,\JS$ are distinct from size two on.
\end{proposition}
\begin{table}[!htbp]\centering\small
\caption{Exact $(e,j)$ in $\GG$. Brackets give minimum sizes.
The column $j=2$ isolates $\JO\setminus\JS$.}
\label{tab:gi-ej-full}
\renewcommand{\arraystretch}{1.4}
\begin{tabular*}{.91\linewidth}{@{\extracolsep{\fill}}ccccc@{}}
\toprule
$e\backslash j$ & $0$ & $1$ & $2$ & $3$\\\midrule
$0$ & $\wcode{0000|-}\,[3]$ & $\wcode{201S|B}\,[2]$ & $\wcode{002S|S}\,[4]$ & $\wcode{003S|S}\,[2]$\\
$1$ & $\wcode{0100|-}\,[3]$ & $\wcode{011S|S}\,[2]$ & $\wcode{012S|S}\,[4]$ & $\wcode{013S|S}\,[2]$\\
$2$ & $\wcode{0200|-}\,[3]$ & $\wcode{321S|S}\,[2]$ & $\wcode{322S|S}\,[4]$ & $\wcode{323S|S}\,[2]$\\
$3$ & $\wcode{130B|-}\,[3]$ & $\wcode{031B|S}\,[2]$ & $\wcode{432B|B}\,[2]$ & $\wcode{633B|3}\,[1]$\\
\bottomrule
\end{tabular*}
\end{table}
\FloatBarrier
\begin{proof}
\emph{Lower bounds.}
One-dimensional members of $\GG$ give $(3,3)$, and
$\mathcal J=\GG$ in size two. In sizes two and three any
$A\in\JO\setminus\JS$ must use the quarter-turn case of
\cref{sec:JO-fixed-blocks}. Indeed a symmetric orthogonal
coefficient gives $\JS$ directly, and a generic rotation forces
Hermiticity. In orthogonal coordinates the quarter-turn block is
$\alpha I_2+\mathrm iY_0$ with $Y_0=bZ+mF+kJ_0$ real and traceless.
For $b^2+m^2>0$ take
\[
 \mathcal P_0=\frac{mZ-bF}{\sqrt{b^2+m^2}},
\]
and otherwise take $Z$. The three matrices $Z,F,J_0$ anticommute
in pairs, so $\mathcal P_0$ is a real symmetric involution
anticommuting with $Y_0$. Extend by $1$ on the possible real
scalar. This gives $e=3$ and proves the size-four lower bounds.

\emph{Attainment.}
For $j=0$ use \eqref{eq:junction-four-exterior},
\eqref{eq:ledger-three-witnesses}, \eqref{eq:junction-singleton-E}
and \cref{ex:short-orbit-words}. In order of increasing $e$, the
$j=1$ column uses $B_3$ of \cref{tab:optimal-separators}, the
shear in \eqref{eq:ledger-two-witnesses}, the idempotent in
\eqref{eq:UA-oblique-two} and \hyperref[ex:aux-G6]{$G(6)$}.
For $j=3$ use $B_7$, the matrix $A_{t=2}$ of \cref{ex:fullcode-At},
\eqref{eq:PT-versus-orthogonal-witness} and $[1]$.
For $j=2$ start with \hyperref[ex:aux-L2]{$L_2=\wmat{432B|B}$}.
The remaining three witnesses are
\begin{equation}
 \begin{aligned}
 \wmat{002S|S}&=2L_2\oplus\wmat{003S|S},\\
 \wmat{012S|S}&=2L_2\oplus\wmat{013S|S},\\
 \wmat{322S|S}&=2L_2\oplus\wmat{323S|S}.
 \end{aligned}
 \label{eq:gi-ej-four}
\end{equation}
The first block has eigenvalues $\pm2\sqrt2$ and the second blocks
have eigenvalues $\pm\mathrm i,\pm\mathrm i\sqrt2,\pm\sqrt2$,
respectively. Each spectrum is closed under conjugation, so the
disjointness forces block diagonal intertwiners. Thus the first
block fixes $j=2$ and the second fixes $e$ and both diamond digits.
The last sum has simple real spectrum and a nonreal diagonal,
giving $s=3$. The other two have $s=0$. Apply
\cref{sec:witness-extension-rule} to extend each cell.
Finally, the exact positions $(e,3)$ distinguish all row thresholds
and $(3,j)$ distinguish all column thresholds, already at size two
for $e,j\in\{1,2,3\}$. This proves the last assertion.
\end{proof}

At size three the six intersections of $\EE,\PP,\PTO$ with
$\mathcal J,\JO$ remain distinct. Indeed
\cref{prop:gi-ej-full} distinguishes all nine intersections
obtained by including the $\JS$ column, already from size two.

\subsection{Real conjugation and antiunitary symmetry \texorpdfstring{$(e,u)$}{(e,u)}}
\label{sec:branch-pair-E-U}
For $(e,u)$, a witness for $\UO$ is already real and invertible,
so $\EE\cap\UO=\UO$. An orthogonal parity is both
real orthogonal and symmetric unitary. Thus every entry in the
$\PTO$ row and column reduces to $\PTO$. \Cref{tab:eu-full} distinguishes
membership in one arm or both.
\begin{center}\small
\renewcommand{\arraystretch}{1.28}
\begin{tabular*}{.94\linewidth}{@{\extracolsep{\fill}}lccccc@{}}
\toprule
$\cap$ & $\UA$ & $\US\cup\UO$ & $\PTO$ & $\US$ & $\UO$\\\midrule
$\EE$ & $\loc{0101|.}$ & $\loc{0102|.}$ & $\loc{0300|.}$ & $\loc{010S|.}$ & $\loc{010O|.}$\\
$\PP$ & $\loc{0201|.}$ & $\loc{0202|.}$ & $\loc{0300|.}$ & $\loc{020S|.}$ & $\loc{020O|.}$\\
$\PTO$ & $\PTO$ & $\PTO$ & $\PTO$ & $\PTO$ & $\PTO$\\
\bottomrule
\end{tabular*}
\end{center}

\begin{figure}[!htbp]\centering
{\small \armkey{ER}{$\EE$}\quad
\armkey{PT}{$\PP$}\quad
\armkey{PTO}{$\PTO$}\quad
\armkey{H}{$\HH$}\quad
\armkey{RSym}{$\RSym$}\quad
\armkey{UA}{$\UA$}\quad
\armkey{US}{$\US$}\quad
\armkey{UO}{$\UO$}\par}\medskip
\begin{minipage}[t]{.49\linewidth}\centering\small
\textbf{(a)}~$n=2$\enspace\textcolor{inkblue}{$\UA=\US=\GG$}\par\smallskip
\begin{tikzpicture}[x=0.827cm,y=0.827cm]
\draw[rounded corners=4pt,draw=inkblue!55,line width=.55pt] (-4.5,-3.45) rectangle (4.5,3.45);
\path[armERline,fill=armER,fill opacity=0.065] (-1,0) circle (3);
\path[armPTline,fill=armPT,fill opacity=0.054] (-1,0) circle (1.95);
\path[armUOline,fill=armUO,fill opacity=0.126] (0.7,0) circle (1.15);
\begin{scope}
  \clip (-1,0) circle (1.95);
  \path[armPTOline,fill=armPTO,fill opacity=0.14] (0.7,0) circle (1.15);
\end{scope}
\begin{scope}
  \clip (0.7,0) circle (1.15);
  \draw[armPTOline] (-1,0) circle (1.95);
\end{scope}
\path[armHline,fill=armH,fill opacity=0.14] (0.4,0) circle (0.5);
\path[armRSymline,fill=armRSym,fill opacity=0.3] (0.62,0) circle (0.24);
\node[minimum] at (3.043,-1.891) {$2$};
\node[minimum] at (-3.298,-0.92) {$2$};
\node[minimum] at (-1.713,0) {$2$};
\node[minimum] at (0.435,-0.818) {$2$};
\node[minimum] at (1.406,0) {$2$};
\node[minimum] at (0.128,0) {$2$};
\node[minimum] at (0.639,0) {$1$};
\EulerTag{\EE}{-3.98,1.83}{-3.71892,1.26785}
\EulerTag{\PP}{-3.8,-2.2}{-2.53662,-1.20054}
\EulerTag{\UO}{2.19,-1.27}{1.54106,-0.7843}
\EulerTag{\HH}{0.11,1.65}{0.25381,0.47815}
\EulerTag{\RSym}{1.32,0.57}{0.82353,0.12718}
\EulerTag{\PTO}{-1.3,0.93}{-0.30581,0.55753}
\end{tikzpicture}\end{minipage}\hfill
\begin{minipage}[t]{.49\linewidth}\centering\small
\textbf{(b)}~$n=3$\enspace\textcolor{inkblue}{$\UA=\US$}\par\smallskip
\begin{tikzpicture}[x=0.827cm,y=0.827cm]
\draw[rounded corners=4pt,draw=inkblue!55,line width=.55pt] (-4.5,-3.45) rectangle (4.5,3.45);
\path[armERline,fill=armER,fill opacity=0.065] (-1,0) circle (3);
\path[armPTline,fill=armPT,fill opacity=0.054] (-1,0) circle (1.95);
\path[armUSline,fill=armUS,fill opacity=0.123] (1,0) circle (3);
\path[armUOline,fill=armUO,fill opacity=0.126] (0.7,0) circle (1.15);
\begin{scope}
  \clip (-1,0) circle (1.95);
  \path[armPTOline,fill=armPTO,fill opacity=0.14] (0.7,0) circle (1.15);
\end{scope}
\begin{scope}
  \clip (0.7,0) circle (1.15);
  \draw[armPTOline] (-1,0) circle (1.95);
\end{scope}
\path[armHline,fill=armH,fill opacity=0.14] (0.4,0) circle (0.5);
\path[armRSymline,fill=armRSym,fill opacity=0.3] (0.62,0) circle (0.24);
\path[armHline,fill=armH,fill opacity=0.14] (2.82,0) circle (0.54);
\node[minimum] at (-3.78,2.68) {$3$};
\node[minimum] at (-3.452,-0.358) {$3$};
\node[minimum] at (2.582,-1.431) {$2$};
\node[minimum] at (0.793,-1.687) {$2$};
\node[minimum] at (-1.202,-0.307) {$2$};
\node[minimum] at (-2.48,0) {$3$};
\node[minimum] at (0.435,-0.818) {$2$};
\node[minimum] at (1.406,0) {$2$};
\node[minimum] at (2.838,0) {$3$};
\node[minimum] at (0.128,0) {$2$};
\node[minimum] at (0.639,0) {$1$};
\EulerTag{\EE}{-3.98,1.83}{-3.71892,1.26785}
\EulerTag{\PP}{-3.8,-2.2}{-2.53662,-1.20054}
\EulerTag{\US}{3.94,2.06}{3.5715,1.54511}
\EulerTag{\UO}{1.46,-1.96}{1.40801,-0.90621}
\EulerTag{\HH}{0.11,1.65}{0.25381,0.47815}
\EulerTag{\RSym}{1.32,0.57}{0.82353,0.12718}
\EulerTag{\HH}{3.99,0.92}{3.25126,0.32498}
\EulerTag{\PTO}{-1.3,0.93}{-0.30581,0.55753}
\end{tikzpicture}\end{minipage}\par\medskip
\begin{minipage}[t]{.49\linewidth}\centering\small
\textbf{(c)}~$4\leq n\leq 7$\par\smallskip
\begin{tikzpicture}[x=0.827cm,y=0.827cm]
\draw[rounded corners=4pt,draw=inkblue!55,line width=.55pt] (-4.5,-3.45) rectangle (4.5,3.45);
\path[armERline,fill=armER,fill opacity=0.065] (-1,0) circle (3);
\path[armPTline,fill=armPT,fill opacity=0.054] (-1,0) circle (2.05);
\path[armUAline,fill=armUA,fill opacity=0.055] (1,0) circle (3);
\path[armUSline,fill=armUS,fill opacity=0.123] (1.25,0.7) circle (2);
\path[armUOline,fill=armUO,fill opacity=0.126] (0.25,-0.65) circle (1.45);
\path[armPTOline,fill=armPTO,fill opacity=0.14] (0.2,0.045) circle (0.63);
\path[armHline,fill=armH,fill opacity=0.14] (0.4,0.045) circle (0.415);
\path[armRSymline,fill=armRSym,fill opacity=0.3] (0.59,0.045) circle (0.209);
\path[armHline,fill=armH,fill opacity=0.14] (2.57,0.72) circle (0.52);
\node[minimum] at (-3.78,2.68) {$3$};
\node[minimum] at (-3.503,-0.307) {$3$};
\node[minimum] at (2.276,-1.84) {$4$};
\node[minimum] at (0.026,-2.453) {$4$};
\node[minimum] at (0.741,-1.636) {$4$};
\node[minimum] at (-1.355,0.613) {$4$};
\node[minimum] at (-2.531,0) {$3$};
\node[minimum] at (-0.435,-1.227) {$4$};
\node[minimum] at (1.304,-0.818) {$2$};
\node[minimum] at (1.202,1.227) {$2$};
\node[minimum] at (2.122,1.789) {$2$};
\node[minimum] at (0.537,-0.818) {$4$};
\node[minimum] at (-0.23,0.051) {$2$};
\node[minimum] at (0.179,0.051) {$2$};
\node[minimum] at (0.588,0.051) {$1$};
\node[minimum] at (2.582,0.716) {$3$};
\node[minimum] at (-0.128,1.278) {$2$};
\node[minimum] at (-0.332,2.351) {$4$};
\EulerTag{\EE}{-3.98,1.83}{-3.71892,1.26785}
\EulerTag{\PP}{-3.8,-2.2}{-2.61542,-1.26211}
\EulerTag{\UA}{3.94,2.06}{3.5715,1.54511}
\EulerTag{\US}{2.87,2.98}{2.42557,2.31803}
\EulerTag{\UO}{1.66,-2.56}{1.14271,-1.79262}
\EulerTag{\PTO}{-1.59,-0.75}{-0.36133,-0.24101}
\EulerTag{\HH}{-1.06,1.43}{0.0406,0.2525}
\EulerTag{\RSym}{0.68,1.85}{0.61185,0.25286}
\EulerTag{\HH}{3.99,0.92}{3.07228,0.85459}
\end{tikzpicture}\end{minipage}\hfill
\begin{minipage}[t]{.49\linewidth}\centering\small
\textbf{(d)}~$n\geq 8$\par\smallskip
\begin{tikzpicture}[x=0.827cm,y=0.827cm]
\draw[rounded corners=4pt,draw=inkblue!55,line width=.55pt] (-4.5,-3.45) rectangle (4.5,3.45);
\path[armERline,fill=armER,fill opacity=0.065] (-1,0) circle (3);
\path[armPTline,fill=armPT,fill opacity=0.054] (-1,0) circle (2.05);
\path[armUAline,fill=armUA,fill opacity=0.055] (1,0) circle (3);
\path[armUSline,fill=armUS,fill opacity=0.123] (1.25,0.7) circle (2);
\path[armUOline,fill=armUO,fill opacity=0.126] (0.25,-0.65) circle (1.45);
\path[armPTOline,fill=armPTO,fill opacity=0.14] (0.2,0.045) circle (0.63);
\path[armHline,fill=armH,fill opacity=0.14] (0.4,0.045) circle (0.415);
\path[armRSymline,fill=armRSym,fill opacity=0.3] (0.59,0.045) circle (0.209);
\path[armHline,fill=armH,fill opacity=0.14] (2.57,0.72) circle (0.52);
\path[armHline,fill=armH,fill opacity=0.14] (1.33,-0.16) circle (0.25);
\node[minimum] at (-3.78,2.68) {$3$};
\node[minimum] at (-3.503,-0.307) {$3$};
\node[minimum] at (2.276,-1.84) {$4$};
\node[minimum] at (0.026,-2.453) {$4$};
\node[minimum] at (0.741,-1.636) {$4$};
\node[minimum] at (-1.355,0.613) {$4$};
\node[minimum] at (-2.531,0) {$3$};
\node[minimum] at (-0.435,-1.227) {$4$};
\node[minimum] at (1.304,-0.818) {$2$};
\node[minimum] at (1.202,1.227) {$2$};
\node[minimum] at (2.122,1.789) {$2$};
\node[minimum] at (0.537,-0.818) {$4$};
\node[minimum] at (-0.23,0.051) {$2$};
\node[minimum] at (0.179,0.051) {$2$};
\node[minimum] at (1.355,-0.153) {$8$};
\node[minimum] at (0.588,0.051) {$1$};
\node[minimum] at (2.582,0.716) {$3$};
\node[minimum] at (-0.128,1.278) {$2$};
\node[minimum] at (-0.332,2.351) {$4$};
\EulerTag{\EE}{-3.98,1.83}{-3.71892,1.26785}
\EulerTag{\PP}{-3.8,-2.2}{-2.61542,-1.26211}
\EulerTag{\UA}{3.94,2.06}{3.5715,1.54511}
\EulerTag{\US}{2.87,2.98}{2.42557,2.31803}
\EulerTag{\UO}{1.66,-2.56}{1.14271,-1.79262}
\EulerTag{\PTO}{-1.59,-0.75}{-0.36133,-0.24101}
\EulerTag{\HH}{-1.06,1.43}{0.0406,0.2525}
\EulerTag{\RSym}{0.68,1.85}{0.61185,0.25286}
\EulerTag{\HH}{3.99,0.92}{3.07228,0.85459}
\EulerTag{\HH}{2.46,-0.45}{1.5762,-0.20341}
\end{tikzpicture}\end{minipage}
\caption[Real conjugation and the antiunitary arms]{Real conjugation and the antiunitary arms in $\GG$.
Numbers give minimum sizes. The extra Hermitian disc in (d)
marks $(\HH\cap\EE)\setminus\PP$. Dropping the Hermitian and
real-symmetric tests gives \cref{tab:eu-full}.}
\label{fig:Euler-E-U}
\end{figure}
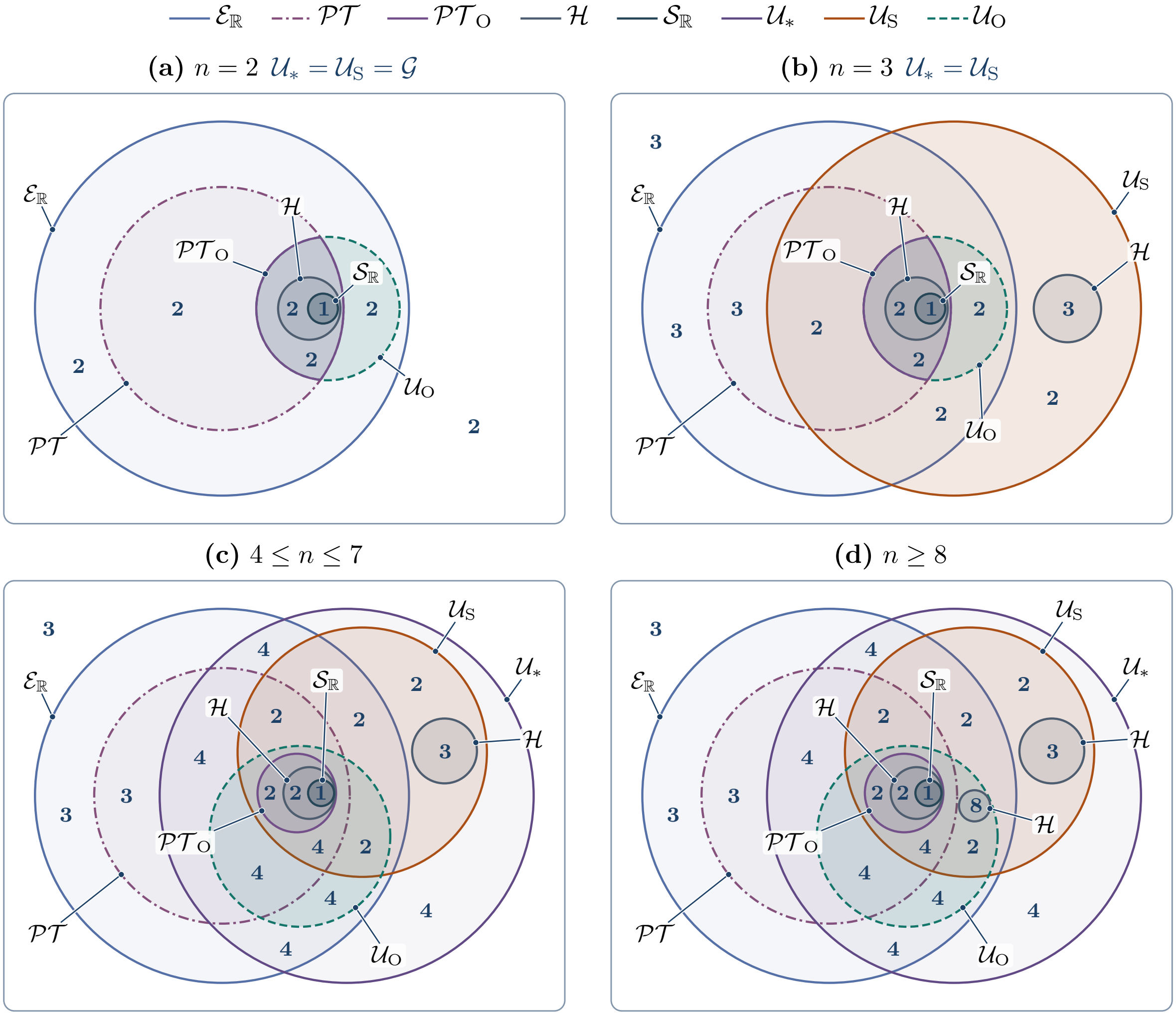

\FloatBarrier
\Needspace{44\baselineskip}
\paragraph{Real conjugation and both antiunitary arms.}
\label{sec:Euler-E-U}
\Cref{fig:Euler-E-U} keeps the entire $e$ chain. In (a) and (b)
the shaded lens $\PP\cap\UO$ equals $\PTO$. From size four the
intersection extends beyond $\PTO$, even within $\US$. The grey
discs together represent $\HH$, with $\RSym$ marked inside $\PTO$.
\FloatBarrier

\paragraph{The two upper real-conjugation rows.}
For the $\EE,\PP$ rows and $\UA,\US$ columns, the predicates
in row order are
$\mathsf E\land\mathsf U$,
$\mathsf E\land\mathsf U_{\mathrm S}$,
$\mathsf P\land\mathsf U$, and
$\mathsf P\land\mathsf U_{\mathrm S}$.
For $n\geq2$,
\[
 \PTO\subsetneq\PP\cap\US\subsetneq\EE\cap\US,
 \qquad
 \PTO\subsetneq\PP\cap\UA\subsetneq\EE\cap\UA.
\]
The oblique $\wmat{321S|S}$ proves each first strict inclusion. The
negative-square $\wmat{013B|B}$ proves each second one: it belongs to
$\EE\cap\US$ at size two but not to $\PP$.
Membership in $\US$ follows from $\UA=\US$ at
that size, and survives disjoint scalar extensions.
Thus real parity and a symmetric unitary witness need not combine
into an orthogonal parity. \Cref{fig:Euler-junction-PT-US}(a)
illustrates this distinction. Panel (b) imposes $\UO$ as well.

\paragraph{Antiunitary square, low dimensions, and the scope of the reductions.}
At $n\leq2$ the $\UA$ and $\US$ columns reduce to their row
classes, since $\US=\UA=\GG$.
In particular, $\PP\cap\US=\PP$. In \cref{fig:Euler-E-U}(a),
requiring $\UO$ as well selects the $u=\bothdepth$ column of
\cref{tab:eu-full}. At $n=2$,
$\PP\subsetneq\US$ is witnessed by $\wmat{003S|S}$.
The equality $\US=\UA$ persists through dimension three, and
its strict failure from four is proved in \cref{prop:UA-position};
the latter separation was already known in \cite{IkramovConjugate}.
At $n=3$ the $\UA$ and $\US$ columns still coincide, but $\wmat{3200|S}$ in
\eqref{eq:UA-PT-separation-three} makes both cells proper in
their real-conjugation row. For every $n\geq4$ there is a strict chain
\[
 \PTO\subsetneq\PP\cap\US\subsetneq\EE\cap\US
 \subsetneq\EE\cap\UA\subsetneq\EE.
\]
The extra strictness in the $\EE$ row uses $\wmat{013O|B}$:
its witness $\diag(J_0,J_0)$ is real, invertible, and unitary,
but it has no symmetric unitary conjugation witness.
The last strictness uses $\wmat{3200|S}$ and its extensions.
The additional PT-row distinction is also strict for every $n\geq4$:
\[
 \PP\cap\US\subsetneq\PP\cap\UA.
\]
The sharp witness and the smaller-size exclusion are proved in
\cref{prop:PT-unitary-square-gap} below.
Restricting the three $e$ rows to the Hermitian pieces gives
$\HH\cap\EE$, $\HH\cap\PTO$, $\HH\cap\PTO$, respectively.
The first two separate at eight.
Conversely $\wmat{003S|S}$ in \eqref{eq:UA-two-without-real}
lies in $\US\setminus\EE$ from dimension two onward, hence outside
$\PP$. The matrix $\wmat{3200|S}$ in
\eqref{eq:UA-PT-separation-three} lies in $\PP\setminus\UA$ from
dimension three, hence outside $\US$.
Disjoint real scalar extensions preserve both exclusions.
These witnesses make each of $\EE,\PP$ incomparable with each
of $\UA,\US$ for every $n\geq3$. The orthogonal-parity row
lies in both arms in every size. The real-symmetric class lies
in every cell.

\paragraph{Three-dimensional signed comparisons.}
These witnesses separate the two branch tops while recording the
real-spectrum and adjoint filters. Their lower bounds were proved in
\cref{lem:junction-pair-triple-lower-bounds}.

\begin{lemma}[The four additional size-three witnesses]
\label{lem:junction-pairs-size-three}
The matrices $\wmat{3200|S}$, $\wmat{030B|-}$,
$\wmat{100S|-}$, and $\wmat{130B|-}$ realize
$\pcode{1100|.}$, $\pcode{0101|.}$, $\pcode{1001|.}$, and $\pcode{1101|.}$,
respectively, in dimension three.
\end{lemma}
\begin{proof}
\emph{The $\pcode{1100|.}$ pair-only sector.}
For $\wmat{3200|S}$ of \eqref{eq:UA-PT-separation-three}, the parity
in \eqref{eq:UA-PT-certificate-three} and the simple real spectrum
give membership in $\PP\cap\QQ$. Its nonreal mixed trace excludes
$\UA$, and hence $\mathcal J$ at size three by \cref{prop:UA-position}.
The matrix $B_{12}$ of \eqref{eq:optimal-F} realizes the same
sector with a positive diagonal metric and no unitary transpose
witness, as recorded by $\wcode{4200|-}$.

\emph{The $\pcode{0101|.}$ pair-only sector.}
For the real $\wmat{030B|-}$, membership in $\EE\cap\UA$ uses the witness $I$.
Its nonreal pair $2\pm\sqrt2\mathrm i$ excludes $\RR$.
Its Hermitian part is $\diag(1,2,3)$, so a unitary adjoint witness
would be diagonal; anticommutation with all three nonzero
skew-Hermitian edges would require three mutually opposite signs.
This excludes $\mathcal J$, by the same triangle argument as
\eqref{eq:intersections-real-triangle}.

\emph{The weighted-shift sectors $\pcode{1001|.}$ and $\pcode{1101|.}$.}
For the pair-only $\pcode{1001|.}$ sector, put
\begin{equation}
 \wmat{100S|-}=(1+\mathrm i)\wmat{130B|-},\qquad
 \wmat{130B|-}=\begin{pmatrix}0&1&0\\0&0&2\\0&0&0\end{pmatrix}.
 \label{eq:junction-minimal-Z3}
\end{equation}
It is nilpotent, hence in $\RR$. With
$U=\diag(1,\mathrm{e}^{-\mathrm i\pi/4},\mathrm{e}^{-\mathrm i\pi/2})$,
$\wmat{100S|-}=U(\sqrt2\wmat{130B|-})U^\dagger$, so it belongs to $\US\subseteq\UA$.
The real weighted shift $\wmat{130B|-}$ lies in $\PTO\cap\US$
via $I$ and has defective real spectrum. It is the classical
weighted-shift obstruction of \cite[Introduction]{GarciaTener}:
any unitary
$\wmat{130B|-}V=V(\wmat{130B|-})^{\mathsf T}$ would reverse its kernel flags and therefore
map $e_1,e_2,e_3$ to scalar multiples of $e_3,e_2,e_1$.
The first column equation then requires unit-modulus scalars
$\alpha,\beta$ to satisfy $2\alpha=\beta$, a contradiction.
Unitary invariance and real scalar scaling of $\mathcal J$ exclude
$\wmat{100S|-}$ as well. Finally its entrywise parts are $X=Y=\wmat{130B|-}$.
A real conjugation witness would both commute and anticommute with
$\wmat{130B|-}$, forcing $\wmat{130B|-}S=0$ and excluding invertibility. Thus
$\wmat{100S|-}\in(\RR\cap\UA)\setminus(\EE\cup\mathcal J)$.

\end{proof}

\begin{lemma}[Unitary real-parity form of an antilinear involution]
\label{lem:unitary-real-parity-form}
Every antilinear involution $C$ on $\C^n$ has, in a suitable
orthonormal basis, the form $\mathcal P K$ with $\mathcal P$ real
and $\mathcal P^2=I$. Consequently
\[
 \GG=\bigcup_{V\in U(n)} V\PP V^\dagger.
\]
The union permits a different basis for each matrix.
For $C=SK$ an orthonormal change of basis sends $S$ to
$V^\dagger S V^*$, a unitary congruence. The coefficient form
is therefore the coninvolution normal form in
\cite[Corollary~8.4]{HornSergeichukUnitary}. Section~9 of that
paper attributes it to Horn and Merino (1993, Theorem~1.5).
We give a polar decomposition proof to make the basis explicit.
\end{lemma}
\begin{proof}
Write the polar decomposition $C=HJ$, where $H>0$ is linear and
$J$ is antiunitary. In matrix notation $C=SK$ and $S=HU$.
The equation $S S^{*}=I$ gives $S=(S^{*})^{-1}$.
Comparing left and right polar decompositions shows
$U=(U^{*})^{-1}$ and $H=U(H^{*})^{-1}U^\dagger$.
Thus $J=UK$ is a conjugation and $JHJ=H^{-1}$.

For each eigenvalue $r>1$ of $H$, choose an orthonormal basis $v_j$
of its eigenspace. Then $Jv_j$ is an orthonormal basis for the
$r^{-1}$ eigenspace. On the paired basis $(v_j,Jv_j)$, $C=HJ$
has real coefficient matrix
\[
 \begin{pmatrix}0&r\\r^{-1}&0\end{pmatrix}.
\]
On the $1$ eigenspace choose a $J$-real orthonormal basis, giving
coefficient $I$. The direct sum is the claimed real involution.
Every $A\in\GG$ has a commuting antilinear involution by the
main equivalence theorem. Changing to the above orthonormal basis
puts $A$ in $\PP$. The converse follows from $\PP\subseteq\GG$
and unitary invariance of $\GG$.
\end{proof}

For $A\in\mathcal J$, \cref{lem:joint-unitary-PT-JO} gives a stronger
simultaneous choice. In one orthonormal basis the matrix admits
both a real parity and a real symmetric orthogonal adjoint witness.

\begin{proposition}[Sharp PT-filtered antiunitary square gap]
\label{prop:PT-unitary-square-gap}
The region $(\PP\cap\UA)\setminus\US$ is empty for $n\leq3$
and nonempty for every $n\geq4$. Hence the minimum dimension is four.
\end{proposition}
\begin{proof}
\emph{Lower bound.}
The lower bound follows from $\UA=\US$ for $n\leq3$.

\emph{A size-four antiunitary certificate.}
The obstruction at four for the antiunitary test is known from
\cite{IkramovConjugate}. Equation~\eqref{eq:eu-pair} gives a
representative with a real orthogonal coefficient. To see how
real parity arises on the unitary orbit, start with the block
triangular matrix
\[
 B=\begin{pmatrix}\mathrm iZ&I_2\\0&2J_0\end{pmatrix},\qquad
 Z=\diag(1,-1),\quad
 J_0=\begin{pmatrix}0&1\\-1&0\end{pmatrix}.
\]
It commutes with $(J_0\oplus J_0)K$, so $B\in\UA$.
Its eigenvalues are $\mathrm i,-\mathrm i,2\mathrm i,-2\mathrm i$.
Any commuting antiunitary preserves the spectral subspace for
$\{\mathrm i,-\mathrm i\}$, namely the first coordinate pair,
and hence its orthogonal complement. It therefore has the form
$\diag(U_1,U_2)K$ with unitary $U_j$. The off-diagonal $I_2$
forces $U_1=U_2=:U$, and the two diagonal blocks give
\[
 ZU=-UZ,\qquad J_0U=UJ_0.
\]
Thus $U=cJ_0$, $|c|=1$, and every commuting antiunitary has
square $-I_4$. In particular $B\notin\US$.

\emph{Realization in the PT branch.}
To construct its PT representative without an existence assumption,
take
\[
 L=\begin{pmatrix}
 1&0&-\mathrm i&\mathrm i/3\\
 0&1&1/3&1\\
 0&0&1&1\\
 0&0&\mathrm i&-\mathrm i
 \end{pmatrix},\qquad
 R=\begin{pmatrix}0&1\\1&0\end{pmatrix}
       \oplus\begin{pmatrix}0&1\\1&0\end{pmatrix}.
\]
Then $L^{-1}BL=\diag(\mathrm i,-\mathrm i,2\mathrm i,-2\mathrm i)$,
so $C=LRK L^{-1}$ is a commuting antilinear involution.
Apply \cref{lem:unitary-real-parity-form} to this $C$, obtaining
an orthonormal basis matrix $V$ and a real involution $\mathcal P$
such that $V^\dagger C V=\mathcal P K$. Define
\[
 \widetilde W:=V^\dagger B V.
\]
It satisfies $\widetilde W\mathcal P
=\mathcal P \widetilde W^{*}$ and $\mathcal P^2=I$,
while unitary invariance preserves $\UA$ membership and $\US$
exclusion. This is an exact spectral construction of a witness;
any orthonormal choices allowed by the lemma suffice.
It cannot belong to $\PTO$, since $\PTO\subseteq\US$.

\emph{Extension.}
Adjoining distinct real scalar eigenvalues gives witnesses in every
larger dimension; restriction to the original spectral summand
preserves the exclusion of an antiunitary involution.
For a fixed representative with every hierarchy coordinate specified,
the ledger uses $\wmat[\mathrm c]{022O|B}$, the explicit
matrix in row $13$ of \cref{tab:four-signed-witnesses}. Its certificates
there also establish the stronger membership in $\JO$.
\end{proof}

This witness has nonreal spectrum. With real spectrum the
threshold increases to eight by
\cref{prop:real-spectrum-unitary-square-gap}.

\paragraph{Local witness key.}
The following witnesses certify the indicated intersections and
exclusions. Their base sizes and definition links are explicit; scalar
extensions follow \cref{sec:witness-extension-rule}.
\begin{center}\small
\begin{tabularx}{\linewidth}{@{}Xcl@{}}
\toprule Signed region & \shortstack{Witness\\size} & Witness and verification\\\midrule
$(\PP\cap\US)\setminus\PTO$ & 2 & $\wmat{321S|S}$, \eqref{eq:UA-oblique-two}\\
$(\EE\cap\US)\setminus\PP$ & 2 & $\wmat{013B|B}$, \eqref{eq:JO-included-nonreal}\\
$\US\setminus\EE$ & 2 & $\wmat{003S|S}$, \eqref{eq:UA-two-without-real}\\
$\PP\setminus\UA$ & 3 & $\wmat{3200|S}$, \eqref{eq:UA-PT-separation-three}\\
$(\PP\cap\UA)\setminus\US$ & 4 & $\wmat[\mathrm c]{022O|B}$, \cref{prop:PT-unitary-square-gap}\\
$(\EE\cap\UA)\setminus\US$ & 4 & $\wmat{013O|B}$, \eqref{eq:UA-minus-without-plus}\\
\bottomrule
\end{tabularx}
\end{center}

\subsubsection{All real-conjugation and antiunitary positions}
\label{sec:eu-full}
The junctions at $\EE,\UO,\PTO$ involve precisely the coordinates
$e,u$. The exact table separates the two arms and their overlap
within each real-conjugation row. The other coordinates are free
subject to membership in $\GG$.

\begin{theorem}[Fourteen exact positions of the two coordinates]
\label{thm:eu-fourteen}
There are $1,5,8,14$ attainable pairs $(e,u)$ in $\GG$ at
$n=1,2,3,\geq4$, respectively. From size four on, the two
implications $\UO\subseteq\EE$ and $\PTO\subseteq\US\cap\UO$
give every exclusion on these coordinates.
\end{theorem}
\begin{table}[!htbp]\centering\small
\caption{Exact $(e,u)$ values inside $\GG$. Each entry gives a
full witness code followed by the minimum size in brackets.
A dash means impossible. The frames here are exact values.}
\label{tab:eu-full}
\renewcommand{\arraystretch}{1.5}\setlength{\tabcolsep}{3pt}
\begin{tabular*}{\linewidth}{@{\extracolsep{\fill}}cccccc@{}}
\toprule
$e\backslash u$ & $0$ & $1$ & $\sqdepth$ & $\cirdepth$ & $\bothdepth$\\\midrule
$0$ & $\wcode{0000|-}\,[3]$ & $\wcode{0011|B}\,[4]$ & $\wcode{003S|S}\,[2]$ & -- & --\\
$1$ & $\wcode{0100|-}\,[3]$ & $\wcode{0111|S}\,[4]$ & $\wcode{013S|S}\,[2]$ & $\wcode{013O|B}\,[4]$ & $\wcode{013B|B}\,[2]$\\
$2$ & $\wcode{3200|S}\,[3]$ & $\wcode{0211|S}\,[4]$ & $\wcode{321S|S}\,[2]$ & $\wcode{023O|B}\,[4]$ & $\wcode{023B|B}\,[4]$\\
$3$ & -- & -- & -- & -- & $\wcode{633B|3}\,[1]$\\
\bottomrule
\end{tabular*}
\end{table}
\FloatBarrier
\begin{proof}
\emph{Lower bounds and exclusions.}
An orthogonal coefficient is real invertible, and an orthogonal
parity supplies both frames. These exclude six of the twenty
formal pairs. At one only the bottom right cell occurs. At two
$\UA=\GG$, excluding the first column. Through three $\UA=\US$,
excluding $u=1,\cirdepth$. The further obstruction
$\PP\cap\UO=\PTO$ through three in \eqref{eq:junction-three-PT}
excludes $(2,\bothdepth)$. These bounds give every printed minimum.

\emph{Previously constructed witnesses.}
The three entries with $u=0$ come from
\eqref{eq:junction-four-exterior}, \eqref{eq:ledger-three-witnesses}
and \eqref{eq:UA-PT-separation-three}, respectively.
The symmetric-only column uses $\wmat{003S|S}$ of
\cref{prop:intertwiner-asymmetry}, $A_{t=2}$ and
\eqref{eq:UA-oblique-two}. The matrix $\wmat{0011|B}$ is
\eqref{eq:diamond-U-parent}. The orthogonal-only and double-frame
columns follow from \cref{sec:diamond-U}, \eqref{eq:eu-pair} and
$[1]$. It remains to realize $e=1,2$ with $u=1$.

\emph{Two real solution lines with opposite signs.}
For $\epsilon=\pm1$ define
\begin{equation}
 \begin{gathered}
 T_\epsilon=\begin{pmatrix}0&2\\\epsilon/2&0\end{pmatrix},
 \qquad B_\epsilon=I_2\otimes T_\epsilon,\\
 N_\epsilon=J_0\otimes I_2+\mathrm iZ\otimes T_\epsilon,
 A_\epsilon=B_\epsilon+N_\epsilon,\\
 z=(3+4\mathrm i)/5,\qquad
 L=\diag(z,1,1,z^*),\qquad C_\epsilon=L A_\epsilon L^\dagger,\\
 C_+=\wmat{0111|S},\qquad C_-=\wmat{0211|S}.
 \end{gathered}
 \label{eq:eu-twists}
\end{equation}
The negative sign recovers $A_-$ in \eqref{eq:eu-pair}.
Since $B_\epsilon^2=\epsilon I$,
$N_\epsilon^2=-(1+\epsilon)I$ and the two commute, expansion gives
\[
 A_\epsilon^3=(2\epsilon-1)A_\epsilon-(4\epsilon+2)B_\epsilon .
\]
In particular $B_\epsilon$ is a real polynomial in $A_\epsilon$.
Also $\tr A_\epsilon^2=-4$, excluding real spectrum. The same
commutant argument as for $A_-$ in \eqref{eq:eu-pair} applies
for either sign. A commuting unitary commutes with
$B_\epsilon,B_\epsilon^{\mathsf T}$ and hence has form
$R\otimes I_2$. Commutation with $A_\epsilon$ forces $R$ scalar.

Before the change of basis the three unitary coefficients for
conjugation, adjoint and transpose are, respectively,
\[
 O=J_0\otimes I_2,\qquad M=F\otimes F,\qquad V=Z\otimes F .
\]
This follows using $T_\epsilon F=FT_\epsilon^{\mathsf T}$.
In each equation all unitary solutions are phase multiples of the
one displayed, since the quotient commutes with $A_\epsilon$.
For $C_\epsilon$ these representatives become $LOL^{\mathsf T}$,
$LML^\dagger$ and $LVL^{\mathsf T}$. The first and third have
entries with phases $z,z^*$ up to real signs. The second
has phases $z^2,1$ among its nonzero entries. Since $z^2$ is
nonreal, no scalar phase makes any one of the three real.
The first coefficient is skew and the third
symmetric. This proves $j=1,u=1,v=\sqdepth$.

Finally $S=J_0\otimes T_\epsilon$ implements conjugation for
$A_\epsilon$ and $LSL^{\mathsf T}=S$. Every real solution for
$C_\epsilon$ multiplied on the right by $S^{-1}$ is real and
commutes with $C_\epsilon$. It therefore commutes with
$LB_\epsilon L^\dagger=I_2\otimes T_{\epsilon,z}$ and with its
entrywise conjugate, where
\[
 T_{\epsilon,z}=\begin{pmatrix}0&2z\\\epsilon z^*/2&0\end{pmatrix}.
\]
The two small matrices span $E_{12},E_{21}$ over $\C$, since
$z^2\ne(z^*)^2$. Thus the real quotient is $R\otimes I_2$.
Writing $L=\diag(z,1)\otimes\diag(1,z^*)$ shows that $R$ must
commute with $Z$ and with
$\left(\begin{smallmatrix}0&z\\-z^*&0\end{smallmatrix}\right)$,
so it is scalar. All real solutions are therefore real multiples
of $S$. Since $S^2=-\epsilon I$, only the negative sign permits
an involution. This proves the remaining digits and all entries.
Disjoint scalar extensions preserve them. Counting the entries
attained by size $n$ gives the asserted totals.
\end{proof}

For instance the five cells in \cref{fig:Euler-junction-real}(a)
are obtained by keeping $e\geq1$ and testing $e\geq2$, the circle
on $u$, and $e=3$. Likewise \cref{fig:Euler-junction-PT-US}(b)
uses the tests $e\geq2$, the square, the circle and $e=3$.
Its nine cells consist of all eight three-test patterns, with
the triple split by the common-witness test.

\subsection{Real conjugation and transpose symmetry \texorpdfstring{$(e,v)$}{(e,v)}}
\label{sec:gi-ev-full}
We complete the comparisons involving $e$ by pairing each of its
three tests with the transpose diamond. The transpose coefficient
may be chosen independently of the real-conjugation coefficient.
As in the $(s,v)$ grid, the last two columns resolve the union
into its arms.
\begin{center}\small
\renewcommand{\arraystretch}{1.28}
\begin{tabular*}{.94\linewidth}{@{\extracolsep{\fill}}lccccc@{}}
\toprule
$\cap$ & $\VT$ & $\VS\cup\VO$ & $\CSym$ & $\VS$ & $\VO$\\\midrule
$\EE$ & $\loc{0100|1}$ & $\loc{0100|2}$ & $\loc{0100|3}$ & $\loc{0100|S}$ & $\loc{0100|O}$\\
$\PP$ & $\loc{0200|1}$ & $\loc{0200|2}$ & $\loc{0200|3}$ & $\loc{0200|S}$ & $\loc{0200|O}$\\
$\PTO$ & $\loc{0300|1}$ & $\loc{0300|2}$ & $\loc{0300|3}$ & $\loc{0300|S}$ & $\loc{0300|O}$\\
\bottomrule
\end{tabular*}
\end{center}
The last row admits two useful substitutions,
\[
 \PTO\cap\VT=\PTO\cap\mathcal J,\qquad
 \PTO\cap\VO=\PTO\cap\JO .
\]
Indeed, fix an orthogonal parity $\mathcal P$. If $AV=VA^{\mathsf T}$,
then $A\mathcal P V^*=\mathcal P V^* A^\dagger$.
The same operation applied to an adjoint coefficient gives a transpose
coefficient. It preserves unitarity and reality. The endpoint
satisfies $\PP\cap\CSym=\PTO\cap\CSym$ by \cref{lem:polar-parity}.

\FloatBarrier
\Needspace{44\baselineskip}
\paragraph{Real conjugation and both transpose arms.}
\Cref{fig:Euler-E-V} resolves the full $(e,v)$ pair in $\GG$.
The green discs together mark $\CSym\cap\GG$. They skip
$\PP\setminus\PTO$ because $\PP\cap\CSym=\PTO\cap\CSym$.
At size four the green region first reaches $\EE\setminus\PP$.
\begin{figure}[!htbp]\centering
{\small \armkey{ER}{$\EE$}\quad
\armkey{PT}{$\PP$}\quad
\armkey{PTO}{$\PTO$}\quad
\armkey{VT}{$\VT$}\quad
\armkey{VS}{$\VS$}\quad
\armkey{VO}{$\VO$}\quad
\armkey{CSym}{$\CSym$}\par}\medskip
\begin{minipage}[t]{.49\linewidth}\centering\small
\textbf{(a)}~$n=2$\enspace\textcolor{inkblue}{$\GG\subseteq\VS=\VT$}\par\smallskip
\begin{tikzpicture}[x=0.827cm,y=0.827cm]
\draw[rounded corners=4pt,draw=inkblue!55,line width=.55pt] (-4.5,-3.45) rectangle (4.5,3.45);
\path[armERline,fill=armER,fill opacity=0.065] (-1,0) circle (3);
\path[armPTline,fill=armPT,fill opacity=0.054] (-1,0) circle (2.25);
\path[armPTOline,fill=armPTO,fill opacity=0.14] (-1,0) circle (1.5);
\path[armVOline,fill=armVO,fill opacity=0.108] (1,0) circle (2.4);
\path[armCSymline,fill=armCSym,fill opacity=0.22] (-0.35,0) circle (0.5);
\node[minimum] at (3.452,-2.402) {$2$};
\node[minimum] at (-3.605,0.307) {$2$};
\node[minimum] at (1.611,-0.256) {$2$};
\node[minimum] at (2.685,-0.256) {$2$};
\node[minimum] at (-2.838,-0.358) {$2$};
\node[minimum] at (0.844,-0.358) {$2$};
\node[minimum] at (-1.969,0) {$2$};
\node[minimum] at (-0.69,0.92) {$2$};
\node[minimum] at (-0.332,0) {$1$};
\EulerTag{\EE}{-3.98,1.83}{-3.71892,1.26785}
\EulerTag{\PP}{-3.8,-2.2}{-2.77302,-1.38524}
\EulerTag{\PTO}{-2.63,2.06}{-2.06066,1.06066}
\EulerTag{\VO}{3.96,1.58}{3.15711,1.05209}
\EulerTag{\CSym}{0.62,-1.37}{-0.04217,-0.39401}
\end{tikzpicture}\end{minipage}\hfill
\begin{minipage}[t]{.49\linewidth}\centering\small
\textbf{(b)}~$n=3$\enspace\textcolor{inkblue}{$\VT=\VS$}\par\smallskip
\begin{tikzpicture}[x=0.827cm,y=0.827cm]
\draw[rounded corners=4pt,draw=inkblue!55,line width=.55pt] (-4.5,-3.45) rectangle (4.5,3.45);
\path[armERline,fill=armER,fill opacity=0.065] (-1,0) circle (3);
\path[armPTline,fill=armPT,fill opacity=0.054] (-1,0) circle (2.25);
\path[armPTOline,fill=armPTO,fill opacity=0.14] (-1,0) circle (1.5);
\path[armVSline,fill=armVS,fill opacity=0.105] (1,0) circle (3);
\path[armVOline,fill=armVO,fill opacity=0.108] (1,0) circle (2.4);
\path[armCSymline,fill=armCSym,fill opacity=0.22] (-0.35,0) circle (0.5);
\path[armCSymline,fill=armCSym,fill opacity=0.22] (2.69,0) circle (0.48);
\node[minimum] at (-3.78,2.68) {$3$};
\node[minimum] at (-3.605,-0.307) {$3$};
\node[minimum] at (3.656,-0.46) {$2$};
\node[minimum] at (-0.128,-2.453) {$2$};
\node[minimum] at (1.611,-0.256) {$2$};
\node[minimum] at (2.429,-1.073) {$2$};
\node[minimum] at (-2.838,-0.358) {$3$};
\node[minimum] at (-0.946,-1.891) {$2$};
\node[minimum] at (0.844,-0.358) {$2$};
\node[minimum] at (-1.713,0) {$2$};
\node[minimum] at (-0.69,0.92) {$2$};
\node[minimum] at (-2.224,0) {$3$};
\node[minimum] at (-0.332,0) {$1$};
\node[minimum] at (2.685,0) {$3$};
\node[minimum] at (-0.946,1.891) {$2$};
\node[minimum] at (-0.128,2.453) {$2$};
\EulerTag{\EE}{-3.98,1.83}{-3.71892,1.26785}
\EulerTag{\PP}{-3.8,-2.2}{-2.77302,-1.38524}
\EulerTag{\PTO}{-2.63,2.06}{-2.06066,1.06066}
\EulerTag{\VS}{3.94,2.06}{3.5715,1.54511}
\EulerTag{\VO}{3.74,-2.31}{3.01281,-1.30713}
\EulerTag{\CSym}{0.62,-1.37}{-0.04217,-0.39401}
\EulerTag{\CSym}{3.99,1.14}{3.04671,0.32118}
\end{tikzpicture}\end{minipage}\par\medskip
\begin{minipage}[t]{.49\linewidth}\centering\small
\textbf{(c)}~$4\leq n\leq 7$\enspace\textcolor{inkblue}{$\VT=\VS$}\par\smallskip
\begin{tikzpicture}[x=0.827cm,y=0.827cm]
\draw[rounded corners=4pt,draw=inkblue!55,line width=.55pt] (-4.5,-3.45) rectangle (4.5,3.45);
\path[armERline,fill=armER,fill opacity=0.065] (-1,0) circle (3);
\path[armPTline,fill=armPT,fill opacity=0.054] (-1,0) circle (2.25);
\path[armPTOline,fill=armPTO,fill opacity=0.14] (-1,0) circle (1.5);
\path[armVSline,fill=armVS,fill opacity=0.105] (1,0) circle (3);
\path[armVOline,fill=armVO,fill opacity=0.108] (1,0) circle (2.4);
\path[armCSymline,fill=armCSym,fill opacity=0.22] (-0.35,0) circle (0.5);
\path[armCSymline,fill=armCSym,fill opacity=0.22] (2,0) circle (0.55);
\node[minimum] at (-3.78,2.68) {$3$};
\node[minimum] at (-3.605,-0.307) {$3$};
\node[minimum] at (3.656,-0.46) {$2$};
\node[minimum] at (-0.128,-2.453) {$2$};
\node[minimum] at (1.457,-0.92) {$2$};
\node[minimum] at (2.429,-1.073) {$2$};
\node[minimum] at (-2.838,-0.358) {$3$};
\node[minimum] at (-0.946,-1.891) {$2$};
\node[minimum] at (0.844,-0.358) {$2$};
\node[minimum] at (-1.713,0) {$2$};
\node[minimum] at (-0.69,0.92) {$2$};
\node[minimum] at (-2.224,0) {$3$};
\node[minimum] at (1.713,0) {$4$};
\node[minimum] at (2.276,0) {$3$};
\node[minimum] at (-0.332,0) {$1$};
\node[minimum] at (-0.946,1.891) {$2$};
\node[minimum] at (-0.128,2.453) {$2$};
\EulerTag{\EE}{-3.98,1.83}{-3.71892,1.26785}
\EulerTag{\PP}{-3.8,-2.2}{-2.77302,-1.38524}
\EulerTag{\PTO}{-2.63,2.06}{-2.06066,1.06066}
\EulerTag{\VS}{3.94,2.06}{3.5715,1.54511}
\EulerTag{\VO}{3.74,-2.31}{3.01281,-1.30713}
\EulerTag{\CSym}{0.62,-1.37}{-0.04217,-0.39401}
\EulerTag{\CSym}{2.16,1.45}{2.11435,0.53798}
\end{tikzpicture}\end{minipage}\hfill
\begin{minipage}[t]{.49\linewidth}\centering\small
\textbf{(d)}~$n\geq 8$\par\smallskip
\begin{tikzpicture}[x=0.827cm,y=0.827cm]
\draw[rounded corners=4pt,draw=inkblue!55,line width=.55pt] (-4.5,-3.45) rectangle (4.5,3.45);
\path[armERline,fill=armER,fill opacity=0.065] (-1,0) circle (3);
\path[armPTline,fill=armPT,fill opacity=0.054] (-1,0) circle (2.25);
\path[armPTOline,fill=armPTO,fill opacity=0.14] (-1,0) circle (1.5);
\path[armVTline,fill=armVT,fill opacity=0.055] (1,0) circle (3);
\path[armVSline,fill=armVS,fill opacity=0.105] (1,0.55) circle (2.13);
\path[armVOline,fill=armVO,fill opacity=0.108] (1,-0.55) circle (2.13);
\path[armCSymline,fill=armCSym,fill opacity=0.22] (-0.35,0) circle (0.5);
\path[armCSymline,fill=armCSym,fill opacity=0.22] (2,0) circle (0.55);
\node[minimum] at (-3.78,2.68) {$3$};
\node[minimum] at (-3.605,-0.307) {$3$};
\node[minimum] at (3.554,0) {$8$};
\node[minimum] at (-0.435,-2.402) {$8$};
\node[minimum] at (1.969,-1.891) {$8$};
\node[minimum] at (0.639,-2.044) {$8$};
\node[minimum] at (-2.838,-0.358) {$3$};
\node[minimum] at (-1.048,-1.789) {$8$};
\node[minimum] at (-0.179,-1.687) {$8$};
\node[minimum] at (0.844,-0.358) {$2$};
\node[minimum] at (1.457,0.92) {$2$};
\node[minimum] at (-1.509,0) {$8$};
\node[minimum] at (-0.741,-1.124) {$8$};
\node[minimum] at (2.224,-0.818) {$2$};
\node[minimum] at (-2.224,0) {$3$};
\node[minimum] at (-0.179,-0.818) {$2$};
\node[minimum] at (1.713,0) {$4$};
\node[minimum] at (2.276,0) {$3$};
\node[minimum] at (-0.332,0) {$1$};
\node[minimum] at (-0.741,1.124) {$2$};
\node[minimum] at (1.969,1.891) {$2$};
\node[minimum] at (-0.179,1.687) {$2$};
\node[minimum] at (-1.048,1.789) {$8$};
\node[minimum] at (0.639,2.044) {$2$};
\node[minimum] at (-0.435,2.402) {$8$};
\EulerTag{\EE}{-3.98,1.83}{-3.71892,1.26785}
\EulerTag{\PP}{-3.8,-2.2}{-2.77302,-1.38524}
\EulerTag{\PTO}{-2.63,2.06}{-2.06066,1.06066}
\EulerTag{\VT}{3.94,2.06}{3.5715,1.54511}
\EulerTag{\VS}{2.87,2.98}{2.25198,2.27321}
\EulerTag{\VO}{3.74,-2.31}{2.78637,-1.71008}
\EulerTag{\CSym}{0.74,0.79}{0.05451,0.29389}
\EulerTag{\CSym}{3.99,1.14}{2.40873,0.36802}
\end{tikzpicture}\end{minipage}
\caption[Real conjugation and the transpose arms]{Real conjugation and the transpose arms in $\GG$.
Numbers give minimum sizes. The dashed blue contour marks $\VO$
even where $\VT=\VS$. Panel (d) separates $\VT$ from $\VS$ at
all four $e$ levels. See \cref{tab:gi-ev-full}.}
\label{fig:Euler-E-V}
\end{figure}
\FloatBarrier

The complex-symmetric column illustrates the first change.
By \eqref{eq:ER-symmetric-identity} and \eqref{eq:symmetric-dimension-collapse}
we have $\CSym\cap\EE=\CSym\cap\PTO$ at sizes two and three.
This equals $\CSym\cap\GG$ at two. At three
$\wmat{3000|3}$ from \eqref{eq:symmetric-Q-outside-PT-three}
lies in $\CSym\cap\GG$ outside $\EE$.

\begin{theorem}[Exact real-conjugation and transpose positions]
\label{thm:gi-ev-full}
Inside $\GG$ the numbers of attainable pairs $(e,v)$ are
$1,9,14,15,23$ for $n=1,2,3,4$--$7,\geq8$, respectively.
From size eight the only impossible pair is $(2,3)$.
\end{theorem}
\begin{table}[!htbp]\centering\footnotesize
\caption{Exact $(e,v)$ in $\GG$. Each code is a witness at the
minimum size in brackets. The empty-set symbol denotes the exterior
of $\VT$ and a dash means impossible.}
\label{tab:gi-ev-full}
\renewcommand{\arraystretch}{1.55}\setlength{\tabcolsep}{2pt}
\begin{tabular*}{\linewidth}{@{\extracolsep{\fill}}ccccccc@{}}
\toprule
$e\backslash v$ & $\varnothing$ & $1$ & $\sqdepth$ & $\cirdepth$ & $\bothdepth$ & $3$\\\midrule
$0$ & $\wcode{0000|-}\,[3]$ & $\wcode{0000|1}\,[8]$ & $\wcode{003S|S}\,[2]$ & $\wcode{0000|O}\,[8]$ & $\wcode{201S|B}\,[2]$ & $\wcode{3000|3}\,[3]$\\
$1$ & $\wcode{0100|-}\,[3]$ & $\wcode{0100|1}\,[8]$ & $\wcode{013S|S}\,[2]$ & $\wcode{0100|O}\,[8]$ & $\wcode{013B|B}\,[2]$ & $\wcode{012O|3}\,[4]$\\
$2$ & $\wcode{0200|-}\,[3]$ & $\wcode{0200|1}\,[8]$ & $\wcode{321S|S}\,[2]$ & $\wcode{0200|O}\,[8]$ & $\wcode{321S|B}\,[2]$ & --\\
$3$ & $\wcode{130B|-}\,[3]$ & $\wcode{031B|1}\,[8]$ & $\wcode{031B|S}\,[2]$ & $\wcode{032B|O}\,[8]$ & $\wcode{233B|B}\,[2]$ & $\wcode{633B|3}\,[1]$\\
\bottomrule
\end{tabular*}
\end{table}
\FloatBarrier
\begin{proof}
\emph{Lower bounds.}
Only real scalars occur at one. All two-level matrices lie in
$\VS$, and through seven $\VT=\VS$ by \cref{prop:diamond-V}.
Thus the first column starts at three and the second and fourth
at eight. In the last column an invertible real solution of
$AS=SA^*$ gives an orthogonal one by polar decomposition, since
the real and imaginary parts are symmetric. Here $A^*=A^\dagger$,
so $\EE\cap\CSym=\JO\cap\CSym$. The reductions in
\cref{prop:expanded-intersection-identities} and
\eqref{eq:symmetric-dimension-collapse} force $e=3$ through size
two and exclude $e=1$ through three. The parity identity excludes
$e=2$ in every size.

\emph{The smaller witnesses.}
The exterior column uses \eqref{eq:junction-four-exterior},
\eqref{eq:ledger-three-witnesses}, the singleton verified below
in \eqref{eq:junction-singleton-E}, and $B_{11}$ of
\cref{tab:optimal-separators}.
The last column uses \eqref{eq:symmetric-Q-outside-PT-three},
\eqref{eq:intersection-four-obstruction} and $[1]$.
In increasing order of $e$, the square column uses $B_7$,
$A_{t=2}$ of \cref{ex:fullcode-At}, the idempotent in
\eqref{eq:UA-oblique-two} and \hyperref[ex:aux-G6]{$G(6)$}.
The double frame uses $B_3,B_4,N_2$ at $e=0,1,3$, respectively.
For $e=2$ take
\begin{equation}
 \wmat{321S|B}=X+\mathrm iY,\qquad
 X=2Z+J_0,\quad Y=Z+2J_0 .
 \label{eq:gi-ev-two}
\end{equation}
Indeed, $X^2=3I$, $Y^2=-3I$ and $XY=-YX$, so the eigenvalues
are $\pm\sqrt6$. The nonreal diagonal excludes a positive diagonal
metric. Every real matrix commuting with $X$ is in $\R I+\R X$,
and anticommutation with $Y$ leaves $\R X$. This line contains
the involution $X/\sqrt3$ and no orthogonal matrix. The transpose
coefficient $Z$ supplies both frames and $A^{\mathsf T}\ne A$.
In size two $\mathcal J=\US=\GG$. A real orthogonal adjoint
coefficient together with $Z$ would supply an orthogonal
conjugation coefficient, already excluded. This verifies all digits.

\emph{The two size-eight columns.}
For $e=3$ use \cref{prop:diamond-V}. To vary $e$ over $0,1,2$
while retaining a unique transpose coefficient up to phase, reuse
the block $T_\epsilon$ of \eqref{eq:eu-twists} with $\epsilon=\pm1$
in a new eight-dimensional construction. Set
\[
 T_\epsilon=\begin{pmatrix}0&2\\\epsilon/2&0\end{pmatrix},\qquad
 D=\diag(1,-1,1,1),\qquad S_\epsilon=D\otimes T_\epsilon,\qquad
 \Omega=I_4\otimes J_0 .
\]
Write $D_{aa}=d_a$ and define the new $A_\epsilon$ in two-by-two blocks
by $(A_\epsilon)_{aa}=aI_2$ for $1\le a\le4$. For $a<b$ take
\[
 \begin{aligned}
 B_{ab}&=(C_{ab}+\mathrm iZ)Z^{(1-d_ad_b)/2},
 & C_{ab}&=\begin{cases}T_\epsilon &(a,b)=(3,4),\\ I_2&\text{otherwise},\end{cases}\\
 (A_\epsilon)_{ab}&=B_{ab},
 &(A_\epsilon)_{ba}&=(\tr B_{ab})I_2-B_{ab}.
 \end{aligned}
\]
The lower block is the adjugate of the upper block, giving
$A_\epsilon\Omega=\Omega A_\epsilon^{\mathsf T}$.
Since $ZT_\epsilon=-T_\epsilon Z$, the upper blocks satisfy
$B_{ab}d_b T_\epsilon=d_aT_\epsilon B_{ab}^*$.
The adjugates satisfy the reversed relation by similarity
covariance of the adjugate and $T_\epsilon^2=\epsilon I$.
Thus $A_\epsilon S_\epsilon=S_\epsilon A_\epsilon^*$,
placing $A_\epsilon$ in $\GG$. For $H=A_\epsilon-\tfrac52I$,
direct multiplication gives
\[
 \tr H^2=6-4\epsilon,\qquad \tr H^3=60-12\epsilon .
\]
Real eigenvalues would imply $|\tr H^3|\leq(\tr H^2)^{3/2}$,
so $s=0$ in both cases.

Put $R=(3I_2+4\mathrm i F)/5$, $z=(3+4\mathrm i)/5$ and
\[
 L=(R\oplus I_2)\otimes I_2,\qquad
 M=I_6\oplus R,\qquad N=I_6\oplus\diag(z,1).
\]
The six new witnesses are
\begin{equation}
 \begin{array}{c|cc}
 e & v=\cirdepth & v=1\\\hline
 0 & \wmat{0000|O}=M A_+ M^\dagger &
     \wmat{0000|1}=N A_+ N^\dagger\\
 1 & \wmat{0100|O}=A_- &
     \wmat{0100|1}=L A_- L^\dagger\\
 2 & \wmat{0200|O}=A_+ &
     \wmat{0200|1}=L A_+ L^\dagger
 \end{array}
 \label{eq:gi-ev-eight}
\end{equation}
Here $LS_\epsilon L^{\mathsf T}=S_\epsilon$ because $RZR^{\mathsf T}=Z$.
For the transpose equation $M\Omega M^{\mathsf T}=\Omega$
since $\det R=1$. In contrast, $N\Omega N^{\mathsf T}$ contains
both $J_0$ and $zJ_0$, and $L\Omega L^{\mathsf T}=(R^2\oplus I_2)\otimes J_0$
has both nonzero real and purely imaginary entries. Neither can
be made real by a phase.

\emph{Uniqueness and exclusions.}
We give small modular certificates to check the solution spaces.
In row order the map $W\mapsto BW-WC$ has matrix
$K(B,C)=B\otimes I_8-I_8\otimes C^{\mathsf T}$. For $A=X+\mathrm iY$
form the three vertical stacks
\[
 \begin{aligned}
 E(A)&=\binom{K(X,X)}{K(Y,-Y)},&
 C(A)&=\binom{K(A,A)}{K(A^\dagger,A^\dagger)},&
 U(A)&=\binom{K(A,A^*)}{K(A^\dagger,A^{\mathsf T})}.
 \end{aligned}
\]
For any such stack $B$ let $g(B)$ be $\det(B^{\mathsf T}B)$
modulo $17$ with $\mathrm i\mapsto4$ after all conjugations.
Let $g_k(B)$ mean the same test after deleting column $k$
(numbered from one). The residues are
\[
 \begin{array}{c|rrrr}
 \epsilon&g_1(C(A_\epsilon))&g(U(A_\epsilon))&
 g_2(E(A_\epsilon))&g_2(E(LA_\epsilon L^\dagger))\\\hline
 -1&10&10&9&9\\
 +1&1&13&13&11
 \end{array}
\]
and $g(E(MA_+M^\dagger))=3$, $g(E(NA_+N^\dagger))=8$.
These integers can be reproduced by forming the stated column
dot products without conjugation and eliminating modulo $17$.
All denominators are units there, so every nonzero residue proves
independence of the tested columns in characteristic zero.

The commutant of $A_\epsilon,A_\epsilon^\dagger$ is therefore
the scalar line, which already contains $I$. Any two unitary
transpose coefficients differ by a commuting unitary, hence by
a phase. The coefficient for $A_\epsilon$ is skew, and unitary
congruence preserves skewness. This proves both transpose columns
using the phase checks above. The full rank of $U(A_\epsilon)$
excludes $\UA$, a property preserved by unitary similarity.
Membership in $\mathcal J$ together with $\VT$ would imply
$\UA$ by composition, so $j=u=0$. Finally the real solution space
for $A_\epsilon$ and $LA_\epsilon L^\dagger$ is exactly
$\R S_\epsilon$, since we exhibited that line and proved rank
at least $63$. Its square sign distinguishes $e=1$ from $e=2$,
and the unequal singular values of $T_\epsilon$ exclude $e=3$.
The last two full ranks give $e=0$. This completes
\eqref{eq:gi-ev-eight}. The extension rule of
\cref{sec:witness-extension-rule} and a count of the cells now
prove the theorem.
\end{proof}

If the two arms are grouped at depth two, there are $1,5,10,11,15$
positions for the same five size ranges. Indeed the three framed
columns merge into one, with first size two in every row. The two
tests $\VT$ and $\VS\cup\VO$ therefore agree on every row through
seven and separate on every row from eight onward.

\subsection{Adjoint and antiunitary symmetries \texorpdfstring{$(j,u)$}{(j,u)}}
\label{sec:branch-pair-J-U}
We next pair the adjoint coordinate $j$ with $u$ and then with
$v$. In the $(j,u)$ grid the three adjoint tests distinguish
$\mathcal J,\JO,\JS$. The last row singles out the Hermitian
endpoint, recorded separately by $s\geq5$.
\Cref{tab:gi-ju-table} gives the exact positions.
\begin{center}\small
\renewcommand{\arraystretch}{1.28}
\begin{tabular*}{.94\linewidth}{@{\extracolsep{\fill}}lccccc@{}}
\toprule
$\cap$ & $\UA$ & $\US\cup\UO$ & $\PTO$ & $\US$ & $\UO$\\\midrule
$\mathcal J$ & $\loc{0011|.}$ & $\loc{0012|.}$ & $\loc{0310|.}$ & $\loc{001S|.}$ & $\loc{001O|.}$\\
$\JO$ & $\loc{0021|.}$ & $\loc{0022|.}$ & $\loc{0320|.}$ & $\loc{002S|.}$ & $\loc{002O|.}$\\
$\JS$ & $\loc{0031|.}$ & $\loc{0032|.}$ & $\loc{0330|.}$ & $\loc{003S|.}$ & $\loc{003O|.}$\\
$\HH$ & $\HH$ & $\HH$ & $\loc{5300|.}$ & $\HH$ & $\loc{5100|.}$\\
\bottomrule
\end{tabular*}
\end{center}

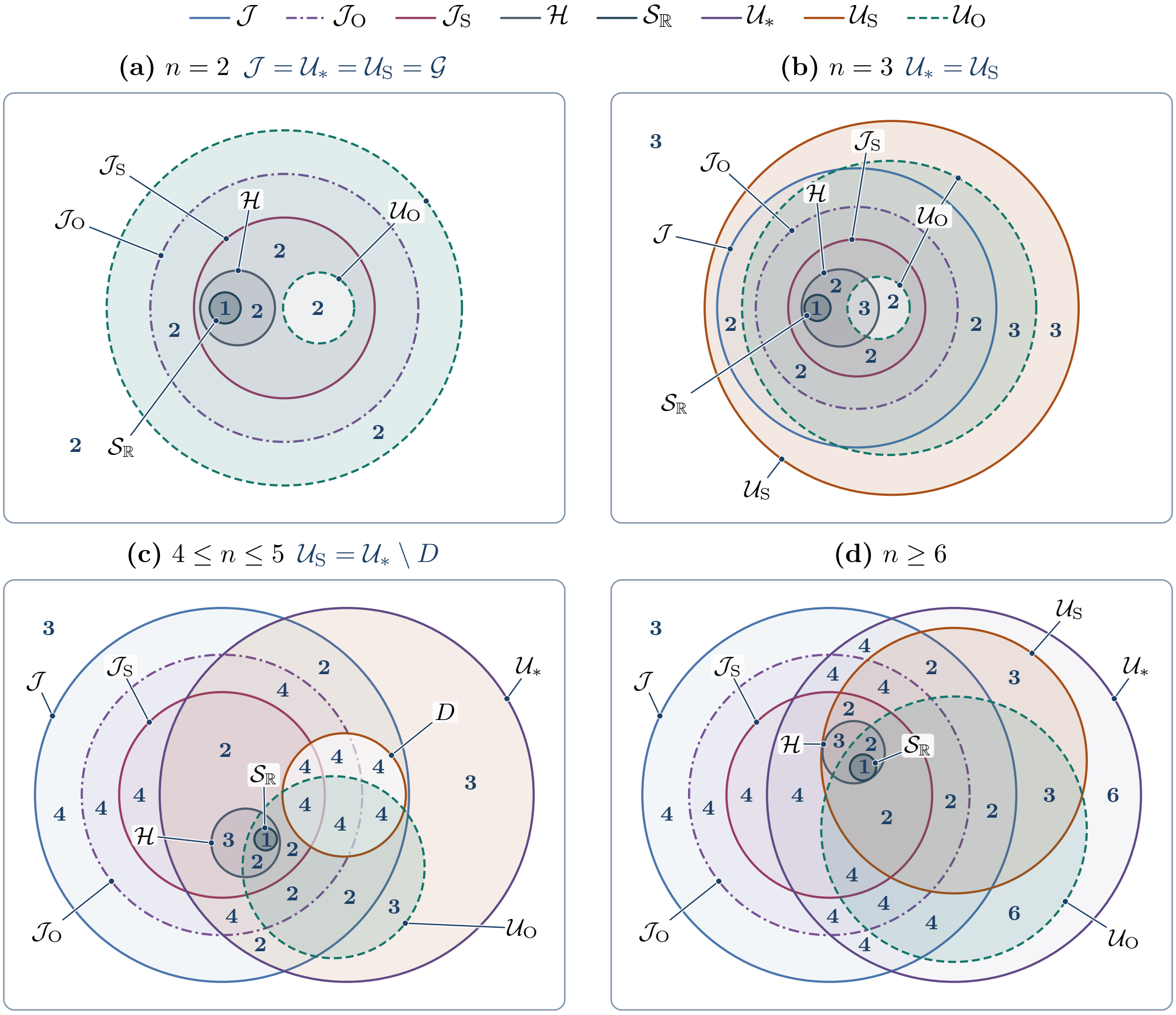
\begin{figure}[!htbp]\centering
{\small \armkey{J}{$\mathcal J$}\quad
\armkey{JO}{$\JO$}\quad
\armkey{JS}{$\JS$}\quad
\armkey{H}{$\HH$}\quad
\armkey{RSym}{$\RSym$}\quad
\armkey{UA}{$\UA$}\quad
\armkey{US}{$\US$}\quad
\armkey{UO}{$\UO$}\par}\medskip
\begin{minipage}[t]{.49\linewidth}\centering\small
\textbf{(a)}~$n=2$\enspace\textcolor{inkblue}{$\mathcal J=\UA=\US=\GG$}\par\smallskip
\begin{tikzpicture}[x=0.827cm,y=0.827cm]
\draw[rounded corners=4pt,draw=inkblue!55,line width=.55pt] (-4.5,-3.45) rectangle (4.5,3.45);
\path[armJOline,fill=armJO,fill opacity=0.06] (0,0) circle (2.15);
\path[armJSline,fill=armJS,fill opacity=0.06] (0,0) circle (1.45);
\path[armUOline,fill=armUO,fill opacity=0.126] (0,0) circle (2.85);
\path[armUOline,fill=white,fill opacity=0.62] (0.55,0) circle (0.57);
\path[armHline,fill=armH,fill opacity=0.14] (-0.75,0) circle (0.6);
\path[armRSymline,fill=armRSym,fill opacity=0.3] (-0.95,0) circle (0.25);
\node[minimum] at (-3.349,-2.198) {$2$};
\node[minimum] at (1.509,-1.993) {$2$};
\node[minimum] at (-1.764,-0.358) {$2$};
\node[minimum] at (-0.077,0.92) {$2$};
\node[minimum] at (-0.435,-0.051) {$2$};
\node[minimum] at (0.537,0) {$2$};
\node[minimum] at (-0.946,0) {$1$};
\EulerTag{\JO}{-3.43,1.42}{-1.97909,0.84007}
\EulerTag{\JS}{-2.75,2.29}{-0.93204,1.11076}
\EulerTag{\UO}{1.96,1.55}{2.27611,1.71517}
\EulerLink{0.87694,0.46692}
\EulerTag{\HH}{-0.54,1.74}{-0.73953,0.59991}
\EulerTag{\RSym}{-2.61,-2.24}{-1.09339,-0.20479}
\end{tikzpicture}\end{minipage}\hfill
\begin{minipage}[t]{.49\linewidth}\centering\small
\textbf{(b)}~$n=3$\enspace\textcolor{inkblue}{$\UA=\US$}\par\smallskip
\begin{tikzpicture}[x=0.827cm,y=0.827cm]
\draw[rounded corners=4pt,draw=inkblue!55,line width=.55pt] (-4.5,-3.45) rectangle (4.5,3.45);
\path[armUSline,fill=armUS,fill opacity=0.123] (0,0) circle (3);
\path[armJline,fill=armJ,fill opacity=0.065] (-0.56,0) circle (2.24);
\path[armJOline,fill=armJO,fill opacity=0.06] (-0.56,0) circle (1.62);
\path[armJSline,fill=armJS,fill opacity=0.06] (-0.56,0) circle (1.1);
\path[armUOline,fill=armUO,fill opacity=0.126] (-0.04,0) circle (2.36);
\path[armUOline,fill=white,fill opacity=0.62] (-0.21,0) circle (0.5);
\path[armHline,fill=armH,fill opacity=0.14] (-0.825,0) circle (0.62);
\path[armRSymline,fill=armRSym,fill opacity=0.3] (-1.19,0) circle (0.21);
\node[minimum] at (-3.78,2.68) {$3$};
\node[minimum] at (2.634,-0.358) {$3$};
\node[minimum] at (1.969,-0.358) {$3$};
\node[minimum] at (1.355,-0.256) {$2$};
\node[minimum] at (-2.582,-0.256) {$2$};
\node[minimum] at (-1.457,-1.022) {$2$};
\node[minimum] at (-0.332,-0.767) {$2$};
\node[minimum] at (-0.895,0.358) {$2$};
\node[minimum] at (0.026,0.102) {$2$};
\node[minimum] at (-0.435,0) {$3$};
\node[minimum] at (-1.202,0) {$1$};
\EulerTag{\US}{-2.14,-2.92}{-1.76336,-2.42705}
\EulerTag{\mathcal J}{-3.67,1.19}{-2.59013,0.94666}
\EulerTag{\JO}{-2.82,2.34}{-1.60132,1.24099}
\EulerTag{\JS}{-0.38,2.68}{-0.63673,1.09732}
\EulerTag{\UO}{0.68,1.47}{1.06795,2.08376}
\EulerLink{0.131,0.36568}
\EulerTag{\HH}{-1.21,1.85}{-1.08702,0.56191}
\EulerTag{\RSym}{-3.48,-1.54}{-1.35989,-0.12343}
\end{tikzpicture}\end{minipage}\par\medskip
\begin{minipage}[t]{.49\linewidth}\centering\small
\textbf{(c)}~$4\leq n\leq 5$\enspace\textcolor{inkblue}{$\US=\UA\setminus D$}\par\smallskip
\begin{tikzpicture}[x=0.827cm,y=0.827cm]
\draw[rounded corners=4pt,draw=inkblue!55,line width=.55pt] (-4.5,-3.45) rectangle (4.5,3.45);
\path[armJline,fill=armJ,fill opacity=0.065] (-1,0) circle (3);
\path[armJOline,fill=armJO,fill opacity=0.06] (-1,0) circle (2.25);
\path[armJSline,fill=armJS,fill opacity=0.06] (-1,0) circle (1.65);
\path[armUAline,fill=armUS,fill opacity=0.1] (1,0) circle (3);
\path[armUSline,fill=white,fill opacity=0.62] (0.96,0) circle (0.99);
\path[armUOline,fill=armUO,fill opacity=0.126] (0.79,-1.16) circle (1.46);
\path[armHline,fill=armH,fill opacity=0.14] (-0.62,-0.77) circle (0.55);
\path[armRSymline,fill=armRSym,fill opacity=0.3] (-0.3,-0.71) circle (0.181);
\node[minimum] at (-3.78,2.68) {$3$};
\node[minimum] at (-3.605,-0.307) {$4$};
\node[minimum] at (2.991,0.204) {$3$};
\node[minimum] at (-0.384,-2.402) {$2$};
\node[minimum] at (1.764,-1.789) {$3$};
\node[minimum] at (1.048,-1.636) {$2$};
\node[minimum] at (-2.94,-0.204) {$4$};
\node[minimum] at (-0.844,-1.942) {$4$};
\node[minimum] at (0.128,-1.584) {$2$};
\node[minimum] at (-0.946,0.716) {$2$};
\node[minimum] at (0.128,-0.869) {$2$};
\node[minimum] at (-2.327,0) {$4$};
\node[minimum] at (-0.895,-0.716) {$3$};
\node[minimum] at (-0.435,-1.073) {$2$};
\node[minimum] at (0.895,-0.46) {$4$};
\node[minimum] at (1.56,-0.307) {$4$};
\node[minimum] at (-0.281,-0.716) {$1$};
\node[minimum] at (0.332,-0.153) {$4$};
\node[minimum] at (0.639,2.044) {$2$};
\node[minimum] at (1.509,0.46) {$4$};
\node[minimum] at (0.332,0.46) {$4$};
\node[minimum] at (0.844,0.613) {$4$};
\node[minimum] at (-0.026,1.687) {$4$};
\EulerTag{\mathcal J}{-3.98,1.83}{-3.71892,1.26785}
\EulerTag{\JO}{-3.8,-2.2}{-2.77302,-1.38524}
\EulerTag{\JS}{-2.63,2.06}{-2.16673,1.16673}
\EulerTag{\UA}{3.94,2.06}{3.5715,1.54511}
\EulerTag{D}{2.58,1.33}{1.71838,0.63636}
\EulerTag{\UO}{3.83,-2.14}{1.9405,-2.05887}
\EulerTag{\HH}{-2.24,-0.65}{-1.17,-0.77}
\EulerTag{\RSym}{-0.33,0.32}{-0.31263,-0.52944}
\end{tikzpicture}\end{minipage}\hfill
\begin{minipage}[t]{.49\linewidth}\centering\small
\textbf{(d)}~$n\geq 6$\par\smallskip
\begin{tikzpicture}[x=0.827cm,y=0.827cm]
\draw[rounded corners=4pt,draw=inkblue!55,line width=.55pt] (-4.5,-3.45) rectangle (4.5,3.45);
\path[armJline,fill=armJ,fill opacity=0.065] (-1,0) circle (3);
\path[armJOline,fill=armJO,fill opacity=0.06] (-1,0) circle (2.25);
\path[armJSline,fill=armJS,fill opacity=0.06] (-1,0) circle (1.65);
\path[armUAline,fill=armUA,fill opacity=0.055] (1,0) circle (3);
\path[armUSline,fill=armUS,fill opacity=0.123] (1,0.55) circle (2.13);
\path[armUOline,fill=armUO,fill opacity=0.126] (1,-0.55) circle (2.13);
\path[armHline,fill=armH,fill opacity=0.14] (-0.61,0.685) circle (0.5);
\path[armRSymline,fill=armRSym,fill opacity=0.3] (-0.46,0.44) circle (0.21);
\node[minimum] at (-3.78,2.68) {$3$};
\node[minimum] at (-3.605,-0.307) {$4$};
\node[minimum] at (3.554,0) {$6$};
\node[minimum] at (-0.435,-2.402) {$4$};
\node[minimum] at (1.969,-1.891) {$6$};
\node[minimum] at (0.639,-2.044) {$4$};
\node[minimum] at (-2.94,-0.204) {$4$};
\node[minimum] at (-0.946,-1.942) {$4$};
\node[minimum] at (-0.128,-1.738) {$4$};
\node[minimum] at (-1.509,0) {$4$};
\node[minimum] at (-0.639,-1.278) {$4$};
\node[minimum] at (0.946,-0.102) {$2$};
\node[minimum] at (1.611,-0.256) {$2$};
\node[minimum] at (-2.327,0) {$4$};
\node[minimum] at (2.531,0) {$3$};
\node[minimum] at (-0.077,-0.358) {$2$};
\node[minimum] at (1.969,1.891) {$3$};
\node[minimum] at (-0.332,0.818) {$2$};
\node[minimum] at (-0.435,0.46) {$1$};
\node[minimum] at (-0.844,0.869) {$3$};
\node[minimum] at (-0.69,1.38) {$2$};
\node[minimum] at (-0.128,1.738) {$4$};
\node[minimum] at (0.639,2.044) {$2$};
\node[minimum] at (-0.946,1.942) {$4$};
\node[minimum] at (-0.435,2.402) {$4$};
\EulerTag{\mathcal J}{-3.98,1.83}{-3.71892,1.26785}
\EulerTag{\JO}{-3.8,-2.2}{-2.77302,-1.38524}
\EulerTag{\JS}{-2.63,2.06}{-2.16673,1.16673}
\EulerTag{\UA}{3.94,2.06}{3.5715,1.54511}
\EulerTag{\US}{2.87,2.98}{2.25198,2.27321}
\EulerTag{\UO}{3.74,-2.31}{2.78637,-1.71008}
\EulerTag{\HH}{-1.62,0.82}{-1.09296,0.81441}
\EulerTag{\RSym}{0.42,0.79}{-0.26266,0.51182}
\end{tikzpicture}\end{minipage}
\caption[The adjoint chain and the antiunitary arms]{Adjoint and antiunitary tests in $\GG$.
Numbers give minimum sizes. In (d) the orange contour encloses
$\US$ and the portion of $\UA$ outside both $\US$ and $\mathcal J$
first appears at six. See \cref{tab:gi-ju-table} for the $(j,u)$ pairs.}
\label{fig:Euler-J-U}
\end{figure}

\FloatBarrier
\Needspace{44\baselineskip}
\paragraph{The adjoint chain and both antiunitary arms.}
\label{sec:UA-intersections}\label{sec:Euler-J-U}
\Cref{fig:Euler-J-U} shows the three adjoint tests, both arms
of $\UA$ and the two marked classes $\HH,\RSym$. In (a) and
(b) $\UO$ is the region between the two dashed green circles.
In (c) the orange disc $D=\UA\setminus\US$ meets $\JS$ and
lies entirely in $\mathcal J$.
\FloatBarrier

\paragraph{The adjoint rows at sizes two and three.}
\label{sec:Euler-UA-dimensions}
In \cref{fig:Euler-J-U}(a) and (b),
$\JS\subseteq\JO\subseteq\mathcal J\subseteq\US=\UA$
by \cref{prop:UA-position}. Hence for each
$\mathcal A\in\{\mathcal J,\JO,\JS\}$,
\[
 \mathcal A\cap\UA=\mathcal A\cap\US=\mathcal A .
\]
The example $\wmat{032B|B}$ in \cref{tab:gi-rj-full} already
separates $\JS$ from $\JO$ at two. At that size the parent
$\UA$ fills $\GG$ and requiring $\UO$ selects $u=\bothdepth$
in \cref{tab:gi-ju-table}. At three $\mathcal J$ becomes a
proper subset of $\US$.

\paragraph{Structural restrictions through dimension five.}
\begin{proposition}[Quaternionic square gaps through dimension five]
\label{prop:quaternion-adjoint-through-five}
\label{prop:four-quaternion-adjoint}
For every $n\leq5$,
\begin{equation}
 \boxed{\UA\setminus\US\subseteq\mathcal J\setminus\RR.}
 \label{eq:four-quaternion-adjoint}
\end{equation}
At size four, every matrix on the left is unitarily irreducible.
\end{proposition}
\begin{proof}
Through size three, $\UA=\US$ by \cref{prop:UA-position}.
We first prove the remaining assertions at size four.
Use the real/quaternionic decomposition of \cref{prop:UA-criteria}.
Any summand of size at most three admits a commuting antiunitary
involution, by \cref{prop:UA-position}. Thus failure of $\US$ in
total dimension four requires a quaternionic summand of size four.
If it were unitarily reducible, every real-type summand would have
size at most three, and every quaternionic-type summand would have
size two. These admit commuting conjugations. Complex-type conjugate
pairs admit the swapping conjugation regardless of their internal
sizes. Combining these conjugations again gives membership in $\US$.
Consequently $A$ is irreducible
and has a commuting antiunitary $\Theta$ with $\Theta^2=-I$.
The real-spectrum exclusion follows from
\cref{lem:small-quaternion-real-spectrum}.

We now construct a unitary adjoint intertwiner. Regard $A$ as a
$2\times2$ quaternionic matrix and write $A=H+T$, where $H$ is
quaternionic Hermitian and $T$ quaternionic skew-Hermitian.
If $H$ were scalar, $A$ would be normal and hence reducible over
$\C$, contrary to the preceding conclusion. Quaternionic unitary
diagonalization therefore gives $H=\diag(h_1,h_2)$, $h_1\ne h_2$.
The off-diagonal entry of $T$ is nonzero, since otherwise the two
quaternionic coordinate lines would reduce $A$. Diagonal unit
quaternions make this entry a positive real $b$, giving
\[
 A\simeq_u
 \begin{pmatrix}h_1I_2+p&bI_2\\-bI_2&h_2I_2+q\end{pmatrix},
 \qquad p^\dagger=-p,\quad q^\dagger=-q,
 \quad\tr p=\tr q=0.
\]
Here $p,q$ are the complex representations of pure imaginary
quaternions. Write $p=\mathrm{i}\bm a\cdot\bm\sigma$ and
$q=\mathrm{i}\bm b\cdot\bm\sigma$, with real three-vectors
$\bm a,\bm b$. Choose a real unit vector $\bm n$ perpendicular
to both and put $F=\bm n\cdot\bm\sigma$. Pauli algebra gives
$F^\dagger=F$, $F^2=I_2$, and $Fp=-pF$, $Fq=-qF$.
Thus $U=\diag(F,-F)$ is a Hermitian unitary and
$AU=UA^\dagger$. Undoing the unitary changes of coordinates proves
$A\in\mathcal J$.

In total dimension five, a matrix in $\UA\setminus\US$ must
contain an irreducible quaternionic summand of size four. Every
smaller quaternionic summand is already realifiable. The remaining
one-dimensional summand is a real scalar. The four-dimensional
quaternionic summand belongs to $\mathcal J$ by
the four-dimensional argument above; adding the scalar preserves
that class. The real-spectrum exclusion at five follows from
\cref{prop:real-spectrum-unitary-square-gap}.
\end{proof}

\paragraph{An invariant-theoretic proof of the adjoint step.}
For $B\in M_2(\mathbb H)$, the six invariants in
\cite[Theorem~3.5]{DjokovicSmith} determine quaternionic unitary
similarity. For the case of a real standard eigenvalue see
\cref{sec:quaternion-traces}. In our normalization the invariants are
\[
 \begin{gathered}
 \operatorname{Tr}_{\mathbb H}(B^k)\ (1\leq k\leq4),\qquad
 \operatorname{Tr}_{\mathbb H}(BB^\dagger),\qquad
 \operatorname{Tr}_{\mathbb H}\bigl(B^2(B^\dagger)^2\bigr),\\
 \operatorname{Tr}_{\mathbb H}B=2\operatorname{Re}\sum_i b_{ii}.
 \end{gathered}
\]
Replacing $B$ by $B^\dagger$ preserves the first four by adjoint
invariance of this real trace, and the last two by cyclicity.
Thus every $2\times2$ quaternionic matrix is quaternionically
unitarily similar to its adjoint. Its complex representation lies
in $\mathcal J$.

\begin{example}[A size-six antiunitary square gap outside the adjoint class]
\label{ex:UA-six-outside-J}
Put $Z=\diag(1,-1)$, $W=\left(\begin{smallmatrix}0&1\\1&0\end{smallmatrix}\right)$,
$J_0=\left(\begin{smallmatrix}0&1\\-1&0\end{smallmatrix}\right)$, and
\begin{equation}
 \wmat{010O|-}=\begin{pmatrix}
 \mathrm{i}Z&I_2&I_2\\
 -I_2&I_2+J_0&I_2\\
 -I_2&-I_2&2I_2+\mathrm{i}W
 \end{pmatrix},\qquad S=\diag(J_0,J_0,J_0).
 \label{eq:general-K6}
\end{equation}
It commutes with $SK$, whose square is $-I$. The Hermitian part
is $\diag(0I_2,I_2,2I_2)$. A matched adjoint intertwiner must be
block diagonal on these three spaces; the three real off-diagonal
$I_2$ couplings require $U_1=-U_2=-U_3$ and $U_2=-U_3$, forcing
all three blocks to vanish. Thus $\wmat{010O|-}\notin\mathcal J$.
A matrix commuting with both $\wmat{010O|-}$ and its adjoint is instead
block diagonal with all blocks equal, and that common block commutes
with both $Z$ and $J_0$. It is scalar. Consequently every commuting
antiunitary is a scalar multiple of $SK$ and has square $-I$;
$\wmat{010O|-}\in\UA\setminus\US$.

Real row reduction gives the entire real conjugation-intertwiner
space as $\R S$, so $e=1$. Its off-diagonal $I_2$ and $-I_2$
blocks exclude complex symmetry. Its spectrum is nonreal by
\cref{prop:real-spectrum-unitary-square-gap}. Thus its exact code is
\wcode{010O|-}, verified independently of the later catalogue.
\end{example}

\begin{corollary}[The antiunitary square gap outside the adjoint class]
\label{prop:UA-outside-J-six}
\begin{equation}
 \UA\setminus(\US\cup\mathcal J)
 \begin{cases}
 =\varnothing,&n\leq5,\\
 \ne\varnothing,&n\geq6.
 \end{cases}
 \label{eq:UA-outside-J-six}
\end{equation}
\end{corollary}
\begin{proof}
\Cref{prop:quaternion-adjoint-through-five} excludes the region through
size five. The witness in \cref{ex:UA-six-outside-J} belongs to it at
size six. The extension rule in \cref{sec:witness-extension-rule}
preserves its memberships and exclusions at every larger size.
\end{proof}

The last two panels of \cref{fig:Euler-J-U} distinguish two
changes. At four $\UA\setminus\US$ first appears and meets
both $\JO$ and $\mathcal J\setminus\JO$, as witnessed by
$\wmat{013O|B}$ and $\wmat{011O|S}$ in \cref{tab:gi-ju-table}.
It stays inside $\mathcal J$ through five by
\cref{prop:four-quaternion-adjoint}. At six $\wmat{010O|-}$
first places a point outside $\mathcal J$ by
\cref{prop:UA-outside-J-six}.

\paragraph{Exact orbit reductions and adjoint refinements.}
Recall the transpose branch $\VT=\{A:A\sim_u A^{\mathsf T}\}$ (UET)
from \cref{sec:intertwiner-comparison}. Its upper class connects the
two unitary orbit conditions through
\begin{equation}
 \boxed{\UA\cap\mathcal J
 =\UA\cap\mathcal V_{\mathsf T}
 =\mathcal J\cap\mathcal V_{\mathsf T},\qquad
 \UA\cap\JO=\JO\cap\mathcal V_{\mathsf T}.}
 \label{eq:UA-J-UET-intersection}
\end{equation}
Indeed transpose, conjugation and adjoint preserve unitary
similarity, and any two of $A\sim_u A^*$,
$A\sim_u A^\dagger$, $A\sim_u A^{\mathsf T}$ imply the third
by transitivity. 
In particular $\mathcal J\cap\US=\US\cap\mathcal V_{\mathsf T}$,
since $\US\subseteq\UA$.
The remaining $\JO\cap\US$ cell keeps the symmetric-unitary
and real-orthogonal predicates together. No simultaneous choice
of a real antiunitary coefficient or a common intertwiner is required.
The diagonalizable and real-spectrum filters are not implicit in
any of these orbit statements.

For $n\geq2$ and $\mathcal X\in\{\UA,\US\}$, the parent and
symmetric-arm columns satisfy
\[
 \HH\subsetneq\JS\cap\mathcal X\subsetneq\JO\cap\mathcal X
 \subsetneq\mathcal J\cap\mathcal X.
\]
All three separating witnesses lie in $\US$. The non-Hermitian
$\wmat{433B|B}$ admits the symmetric exchange coefficient in
\eqref{eq:junction-nonhermitian-witness}. The matrix $\wmat{432B|B}$
of the \hyperref[ex:aux-L2]{$L_2$ example} lies in $\JO\setminus\JS$,
and $\wmat{331B|S}$ lies in $\mathcal J\setminus\JO$ by
\cref{sec:two-adjoint-local}. Disjoint real scalar extensions
preserve each separation. The $\HH$ row reduces to $\HH$ in
the $\UA$, union and $\US$ columns. Its $\UO$ entry is
$\HH\cap\EE$ by \eqref{eq:gi-rv-endpoints}, a proper subset of
$\HH$ from size three by \cref{ex:hermitian-triangle}.
Every column contains $\RSym$.

\paragraph{Two-dimensional signed comparisons.}
At size two $\mathcal J\cap\UA=\GG$. All four patterns of
membership in $\RR,\EE$ occur there. The common region
$\pcode{1111|.}$ already occurs at size one and is represented
at size two by \eqref{eq:junction-common-diagonal}. The other
three patterns first occur at size two by
\cref{lem:junction-pair-triple-lower-bounds} and the following witnesses.

\begin{lemma}[The three size-two pair-only and triple-only witnesses]
\label{lem:junction-pairs-size-two}
In the order $\RR,\EE,\mathcal J,\UA$, the matrices
$\wmat{003S|S}$, $\wmat{201S|B}$, and $\wmat{033B|B}$ realize
$\pcode{0011|.}$, $\pcode{1011|.}$, and $\pcode{0111|.}$, respectively,
in dimension two.
\end{lemma}
\begin{proof}
\emph{The $\pcode{0011|.}$ pair-only sector.}
The matrix
\begin{equation}
 \wmat{003S|S}=\begin{pmatrix}\mathrm i&1\\0&-\mathrm i\end{pmatrix},\qquad
 U_2=\frac1{\sqrt5}\begin{pmatrix}1&-2\mathrm i\\-2\mathrm i&1\end{pmatrix}
 \label{eq:UA-two-without-real}
\end{equation}
has $\wmat{003S|S}U_2=U_2(\wmat{003S|S})^*$ and $U_2U_2^\dagger=U_2U_2^*=I$.
The equality $\mathcal J=\GG$ at size two supplies its adjoint
membership. Its real conjugation intertwiners are exactly $\R E_{12}$,
all singular. Thus $\wmat{003S|S}\in\US\setminus\EE$, also excluding
real involutory parity. Its eigenvalues $\pm\mathrm i$ also exclude $\RR$.

\emph{The $\pcode{1011|.}$ triple-only sector.}
For the triple-only $\pcode{1011|.}$ row, the existing
$\wmat{201S|B}=(1+\mathrm i)N_2$ is real-spectrum and belongs to
$\mathcal J=\UA=\GG$ at size two. Its equal nonzero entrywise
parts exclude every real invertible conjugation witness by the same
commutation/anticommutation argument. This verifies the $\pcode{1011|.}$ row at size two.

\emph{The $\pcode{0111|.}$ triple-only sector.}
The real rotation $\wmat{033B|B}=J_0$ has real conjugation and
antiunitary coefficient $I$, and
$J_0\sigma_x=\sigma_xJ_0^{\mathsf T}$ supplies its orthogonal adjoint
witness. Its eigenvalues $\pm\mathrm i$ exclude $\RR$.
This verifies the $\pcode{0111|.}$ triple-only row directly.
\end{proof}

\paragraph{The common adjoint--antiunitary region need not have real spectrum.}
\label{sec:JU-nonreal-witness}
At the projected Hermitian junction the pair-only sector
$(\JO\cap\UA)\setminus\QQ$ is nonempty already in dimension two.
The real matrix
\[
 \wmat{033B|B}=\begin{pmatrix}0&1\\-1&0\end{pmatrix}=F(-1)
\]
has antiunitary witness $K$ and real orthogonal adjoint witness
$O=\left(\begin{smallmatrix}0&1\\1&0\end{smallmatrix}\right)$:
direct multiplication gives
$\wmat{033B|B}O=O(\wmat{033B|B})^\dagger$.
Since $O^{\mathsf T}=O$, this also proves $\wmat{033B|B}\in\JS$.
Its nonreal eigenvalues $\pm\mathrm i$ exclude $\RR$,
hence also $\QQ$ and $\HH$.
Disjoint real scalar extensions preserve these properties.

\paragraph{Pairwise sectors around the Hermitian junction.}
Together, \cref{sec:RJ-antiunitary-refinement,sec:RU-adjoint-exclusion,sec:JU-nonreal-witness}
certify that, for $n\geq4$, each pair among $\QQ,\JO,\UA$
has points outside the third class.
\Cref{tab:junction-H-witnesses} gives the first size of each
pair-only region and of both parts of the triple overlap.
Through size three, $\JO\subseteq\UA$ excludes the first row.
At size one each of $\QQ,\JO,\UA$ consists of the real scalars,
so only the Hermitian row occurs. This proves all lower bounds.
The non-Hermitian triple witness is proved in
\cref{prop:hierarchy-H-common-gap}, and $[1]$ certifies the
Hermitian region.
Disjoint real scalar extensions preserve all entries, including
the exclusions, by the block-intertwiner argument of
\cref{sec:witness-extension-rule}.

\begin{table}[!htbp]\centering\small
\begin{tabular}{@{}lccccr@{}}
\toprule Witness & $\QQ$ & $\JO$ & $\UA$ & $\HH$ & Minimum size\\\midrule
$\wmat{3030|-}$ & $1$ & $1$ & $0$ & $0$ & $4$\\
$\wmat{331B|S}$ & $1$ & $0$ & $1$ & $0$ & $2$\\
$\wmat{033B|B}$ & $0$ & $1$ & $1$ & $0$ & $2$\\\midrule
$\wmat{433B|B}$ & $1$ & $1$ & $1$ & $0$ & $2$\\
$[1]$ & $1$ & $1$ & $1$ & $1$ & $1$\\\bottomrule
\end{tabular}
\caption{Sharp minimum sizes for pair-only and triple regions around
the projected Hermitian junction in \cref{fig:Euler-junction-H-common}(a).
The digits $1,0$ mean membership and exclusion, respectively.
The first three rows are justified in
\cref{sec:RJ-antiunitary-refinement,sec:RU-adjoint-exclusion,sec:JU-nonreal-witness}
and the fourth in \cref{prop:hierarchy-H-common-gap}.
Here $\wmat{331B|S}=G(3)$ and $\wmat{033B|B}=F(-1)$
in the families of \eqref{eq:intersections-two-families}.}
\label{tab:junction-H-witnesses}
\end{table}\FloatBarrier

\paragraph{The antiunitary square gap in all three adjoint classes.}
Fix $\mathcal A\in\{\mathcal J,\JO,\JS\}$. For $n\leq3$,
$\mathcal A\subseteq\mathcal J\subseteq\US=\UA$ by
\cref{prop:UA-position}. Hence both intersections with
$\US,\UA$ equal $\mathcal A$. For every $n\geq4$,
\[
 \mathcal A\cap\US\subsetneq\mathcal A\cap\UA\subsetneq\mathcal A.
\]
For the first strict inclusion take $\wmat{013O|B}\in\UA\setminus\US$
from \eqref{eq:UA-minus-without-plus}. Put
\[
 W_0=\begin{pmatrix}0&1\\1&0\end{pmatrix},
 \qquad O=\diag(W_0,-W_0).
\]
Direct multiplication gives $\wmat{013O|B}O=O(\wmat{013O|B})^\dagger$.
Since $O=O^{\mathsf T}=O^{-1}$ is real, this witnesses $\JS$.
For the second inclusion, $\wmat{3030|-}$ lies in
$(\QQ\cap\JS)\setminus\UA$ by \eqref{eq:UA-J-separation-four}
and its phase calculation. Both witnesses extend by disjoint real
scalar blocks. In the reverse direction the weighted shift
$\wmat{130B|-}\in\US\setminus\mathcal J$ of
\cref{ex:short-orbit-words} excludes all three adjoint classes.
Thus from size four each $\mathcal A$ is incomparable with each
of $\UA,\US$, even though all six intersections properly contain
$\HH$. The matrix $\wmat{013O|B}$ has nonreal spectrum by
\cref{prop:four-quaternion-adjoint}. Requiring real
spectrum raises the first size of the square gap to eight.

\paragraph{Real-spectrum gaps in all three adjoint classes.}
\begin{theorem}[Six filtered adjoint--antiunitary gaps start at eight]
\label{thm:adjoint-antiunitary-eight}
For $\mathcal A\in\{\mathcal J,\JO,\JS\}$ and
$\mathcal L\in\{\QQ,\RR\setminus\QQ\}$,
\begin{equation}
 (\mathcal A\cap\mathcal L\cap\UA)\setminus\US
 \begin{cases}
 =\varnothing,&n\leq7,\\
 \ne\varnothing,&n\geq8.
 \end{cases}
 \label{eq:adjoint-antiunitary-eight}
\end{equation}
The minimum dimension is eight in all six cases. Both the
diagonalizable witness $\wmat{313O|B}$ and the defective witness
$\wmat{113O|B}$ admit a real symmetric orthogonal adjoint coefficient.
\end{theorem}
\noindent\emph{Lower bound.}
\Cref{prop:real-spectrum-unitary-square-gap} excludes all six regions
through dimension seven, even without an adjoint condition.

To attain the lower bound eight, we use a commutant reduction and
two separate witness certificates. The reduction prepares the
diagonalizable construction; the final proof combines both spectral
types with extension.

\begin{lemma}[Unitary commutants after a positive quaternionic similarity]
\label{lem:quaternionic-positive-commutant}
Let $D=\diag(d_1I_2,\ldots,d_mI_2)$ with distinct real $d_j$, and set
$\Theta_0=(I_m\otimes J_0)K$, where
$J_0=\left(\begin{smallmatrix}0&1\\-1&0\end{smallmatrix}\right)$.
Suppose $R>0$ commutes with $\Theta_0$ and the joint commutant of
$D,R$ is $\C I$. Then every unitary commuting with $A=R^{-1}DR$
is scalar.
\end{lemma}
\begin{proof}
Let $U$ be a unitary commuting with $A$, and set $V=RUR^{-1}$,
$G=R^{-2}$. Then
\[
 VD=DV,\qquad V^\dagger GV=G.
\]
The positive Hermitian $G$ commutes with $\Theta_0$.
Its compression to the $j$th coordinate pair $E_j$ is therefore
$g_jI_2$, $g_j>0$: a Hermitian $2\times2$ matrix commuting with
$J_0K$ is scalar. Indeed the intertwining equation for
$\left(\begin{smallmatrix}a&z\\z^*&d\end{smallmatrix}\right)$
gives $a=d$ and $z=0$.
Since the $d_j$ are distinct, $V$ is block diagonal on the $E_j$.
The diagonal blocks of $V^\dagger GV=G$ give
$V_j^\dagger V_j=I_2$. Thus $V$ is unitary, so it commutes with
$G$ and with $R=G^{-1/2}$. It follows that $U=V$.
This unitary commutes with both $D$ and $R$, and is therefore scalar.
\end{proof}

\begin{lemma}[A diagonalizable size-eight adjoint--antiunitary certificate]
\label{lem:adjoint-antiunitary-eight-Q}
The matrix $\wmat{313O|B}$ defined below belongs to
$(\JS\cap\QQ\cap\UA)\setminus\US$.
\end{lemma}
\begin{proof}
\emph{Construction and positive memberships.} Set
\begin{equation}
 \begin{gathered}
 B=\begin{pmatrix}0&1&1&1\\-1&0&1&\mathrm i\\-1&-1&0&0\\-1&-\mathrm i&0&0\end{pmatrix},
 \quad L=\begin{pmatrix}0&B\\B^\dagger&0\end{pmatrix},\\
 D=\diag(1,2,3,4,1,2,3,4),\qquad
 R=(I+L/4)(I-L/4)^{-1},\qquad \wmat{313O|B}=R^{-1}DR,\\
 M=\diag(I_4,-I_4),\qquad
 S=\begin{pmatrix}0&I_4\\-I_4&0\end{pmatrix}.
 \end{gathered}
 \label{eq:adjoint-antiunitary-Aq}
\end{equation}
The Hermitian $L$ has maximum absolute row sum three, so $\|L\|\leq3$.
The Cayley transform $R$ is therefore Hermitian positive definite:
its eigenvalues are $(1+\lambda/4)/(1-\lambda/4)>0$ for
$\lambda\in\spec L\subseteq[-3,3]$. Since $B^{\mathsf T}=-B$,
\[
 LS=SL^*,\quad DS=SD,\quad MLM=-L,\quad MDM=D.
\]
Thus $RS=SR^*$ and $MRM=R^{-1}$, giving
\begin{equation}
 \begin{gathered}
 \wmat{313O|B}S=S(\wmat{313O|B})^*,\qquad
 \wmat{313O|B}M=M(\wmat{313O|B})^\dagger,\\
 SS^*=-I,\qquad M^{\mathsf T}M=M^2=I.
 \end{gathered}
 \label{eq:adjoint-antiunitary-Aq-structures}
\end{equation}
The real symmetric orthogonal $M$ proves $\JS$ membership,
and $SK$ is a commuting antiunitary. Hence
$\wmat{313O|B}\in\JS\cap\UA$. Similarity to $D$ gives
\[
 \chi_{\wmat{313O|B}}(t)=\prod_{j=1}^4(t-j)^2,\qquad
 m_{\wmat{313O|B}}(t)=\prod_{j=1}^4(t-j).
\]
In particular it is in $\QQ$; explicitly $R^2>0$ is a positive metric.

\emph{Joint commutant.}
We verify the hypothesis of \cref{lem:quaternionic-positive-commutant}.
Regroup coordinates
as the pairs $E_j=\Span\{e_j,e_{j+4}\}$, and put
\[
 J_0=\begin{pmatrix}0&1\\-1&0\end{pmatrix},\qquad
 X_0=\begin{pmatrix}0&1\\1&0\end{pmatrix}.
\]
In this paired order, the upper nonzero blocks of $L$ are
\[
 L_{12}=L_{13}=L_{14}=L_{23}=J_0,\qquad L_{24}=\mathrm iX_0,
 \qquad L_{ji}=L_{ij}^\dagger.
\]
Every matrix commuting with $D$ is block diagonal on these pairs.
Commutation with $L$ makes its first block commute with both cycle products
\[
 L_{12}L_{23}L_{31}=J_0,\qquad
 L_{12}L_{24}L_{41}=-\mathrm iX_0.
\]
The common commutant of $J_0,\mathrm iX_0$ in $M_2(\C)$ is scalar.
The invertible edges $12,13,14$ then force all four blocks to be the
same scalar. Hence the joint commutant of $D,L$ is $\C I$.

Since $L=4(R-I)(R+I)^{-1}$, the joint commutant of $D,R$
is also $\C I$. In the paired order $SK=(I_4\otimes J_0)K$.
\Cref{lem:quaternionic-positive-commutant} therefore shows that every
unitary commuting with $\wmat{313O|B}$ is scalar.

\emph{Exclusion of an antiunitary involution.}
If $\Xi$ is any commuting antiunitary, $\Xi(SK)^{-1}$ is a commuting
unitary and is therefore scalar. Consequently $\Xi=cSK$, $|c|=1$,
and $\Xi^2=-I$. No commuting antiunitary involution exists, proving
$\wmat{313O|B}\notin\US$.
\end{proof}

\begin{lemma}[A defective size-eight adjoint--antiunitary certificate]
\label{lem:adjoint-antiunitary-eight-defective}
The matrix $\wmat{113O|B}$ defined below belongs to
$(\JS\cap(\RR\setminus\QQ)\cap\UA)\setminus\US$.
\end{lemma}
\begin{proof}
\emph{Construction and positive memberships.} Put
\begin{equation}
 \begin{gathered}
 X_0=\begin{pmatrix}0&1\\1&0\end{pmatrix},\quad
 Z_0=\diag(1,-1),\quad
 \wmat{113O|B}=\begin{pmatrix}
 0&I_2&\mathrm iX_0&0\\
 0&0&I_2&\mathrm iZ_0\\
 0&0&0&I_2\\0&0&0&0
 \end{pmatrix},\\
 O=F_4\otimes\frac{Z_0-X_0}{\sqrt2},\qquad
 \Theta=(I_4\otimes J_0)K,
 \end{gathered}
 \label{eq:adjoint-antiunitary-Ad}
\end{equation}
where $F_4$ is the real reversal matrix and
$J_0=\left(\begin{smallmatrix}0&1\\-1&0\end{smallmatrix}\right)$. Since $X_0,Z_0$ are real
symmetric involutions that anticommute, $(Z_0-X_0)/\sqrt2$ is real
orthogonal and symmetric. Direct block multiplication gives
\[
 \wmat{113O|B}O=O(\wmat{113O|B})^\dagger,\qquad
 O^{\mathsf T}O=O^2=I,\qquad
 [\wmat{113O|B},\Theta]=0,\qquad\Theta^2=-I.
\]
The reversal $F_4$ is symmetric, so $O^{\mathsf T}=O$. This proves
$\wmat{113O|B}\in\JS\cap\UA$.
Also $(\wmat{113O|B})^4=0$ and its third power has $I_2$ in block $14$.
Thus it is real-spectrum and defective.

\emph{Exclusion of an antiunitary involution.}
For $1\leq k\leq3$, back substitution gives
$\ker (\wmat{113O|B})^k=E_1\oplus\cdots\oplus E_k$, now using
the four consecutive coordinate pairs. A commuting antiunitary
preserves this flag and, by isometry, its orthogonal differences.
It therefore has coefficient $\diag(C_1,C_2,C_3,C_4)$ with unitary
$C_j$. The three $I_2$ blocks give $C_1=C_2=C_3=C_4=:C$.
The other two blocks require
\[
 X_0C=-CX_0,\qquad Z_0C=-CZ_0.
\]
These force $C=cJ_0$, $|c|=1$, so every commuting antiunitary again
squares to $-I$. Hence $\wmat{113O|B}\notin\US$.
\end{proof}

\begin{proof}[Completion of the proof of \cref{thm:adjoint-antiunitary-eight}]
\emph{Attainment of the lower bound.}
\Cref{lem:adjoint-antiunitary-eight-Q,lem:adjoint-antiunitary-eight-defective}
supply the diagonalizable and defective witnesses at size eight.
Both belong to $\JS\subseteq\JO\subseteq\mathcal J$, so each
realizes its spectral layer in all three adjoint classes.

\emph{Extension.}
Adjoining distinct real scalar blocks disjoint from their spectra
preserves the spectral type. Extend the symmetric orthogonal
adjoint coefficient by $I$ and the commuting antiunitary by
ordinary conjugation on the new coordinates.
A commuting antiunitary involution would restrict to one on the
original spectral summand, contradicting the exclusions.
This gives all six gaps in every $n\geq8$.
\end{proof}

\paragraph{Local witness key.}
In each row containing $\mathcal A$, the same witness works for
$\mathcal A=\mathcal J,\JO,\JS$. Its scalar extensions follow
\cref{sec:witness-extension-rule}.
\begin{center}\small
\begin{tabularx}{\linewidth}{@{}Xcl@{}}
\toprule Signed region & \shortstack{Witness\\size} & Witness and verification\\\midrule
$(\mathcal A\cap\UA)\setminus\QQ$ & 2 & $\wmat{033B|B}$, \cref{sec:JU-nonreal-witness}\\
$(\mathcal A\cap\QQ)\setminus\UA$ & 4 & $\wmat{3030|-}$, \cref{lem:junction-pairs-size-four}\\
$(\mathcal A\cap\UA)\setminus\US$ & 4 & $\wmat{013O|B}$, \eqref{eq:UA-minus-without-plus}\\
$\US\setminus\mathcal J$ & 3 & $\wmat{130B|-}$, \cref{ex:short-orbit-words}\\
$(\QQ\cap\mathcal A\cap\UA)\setminus\US$ & 8 & $\wmat{313O|B}$, \cref{thm:adjoint-antiunitary-eight}\\
$((\RR\setminus\QQ)\cap\mathcal A\cap\UA)\setminus\US$ & 8 & $\wmat{113O|B}$, same theorem\\
\bottomrule
\end{tabularx}
\end{center}

\subsubsection{The symmetric adjoint and orthogonal antiunitary refinements}
\label{sec:gi-ju-full}
For $\mathcal A\in\{\mathcal J,\JO,\JS\}$, the second column of
the $(j,u)$ grid is $(\mathcal A\cap\US)\cup(\mathcal A\cap\UO)$.
The third column adds the common-witness condition $e=3$.
\Cref{sec:gi-ju-endpoint} gives its minima after the two
diamonds have been compared.
The product rules give $\mathcal A\cap\UA=\mathcal A\cap\VT$
for all three choices of $\mathcal A$. For $\JO$ and $\JS$
they also give $\mathcal A\cap\UO=\mathcal A\cap\VO$.
The same product rules allow distinct coefficients in the two tests.

\begin{proposition}[Exact adjoint and antiunitary depths]
\label{prop:gi-ju-depths}
Inside $\GG$ the numbers of pairs $(j,u)$ are $1,5,8,18,20$ for
$n=1,2,3,4$--$5,\geq6$, respectively. All twenty pairs persist
from their first sizes in \cref{tab:gi-ju-table}.
\end{proposition}
\begin{table}[!htbp]\centering\small
\caption{Exact $(j,u)$ in $\GG$. Each witness attains the minimum
size in brackets for the two indicated depths.}
\label{tab:gi-ju-table}
\renewcommand{\arraystretch}{1.45}\setlength{\tabcolsep}{3pt}
\begin{tabular*}{\linewidth}{@{\extracolsep{\fill}}cccccc@{}}
\toprule
$j\backslash u$ & $0$ & $1$ & $\sqdepth$ & $\cirdepth$ & $\bothdepth$\\\midrule
$0$ & $\wcode{0000|-}\,[3]$ & $\wcode{0001|-}\,[6]$ & $\wcode{000S|-}\,[3]$ & $\wcode{010O|-}\,[6]$ & $\wcode{130B|-}\,[3]$\\
$1$ & $\wcode{0010|-}\,[4]$ & $\wcode{0011|B}\,[4]$ & $\wcode{201S|B}\,[2]$ & $\wcode{011O|S}\,[4]$ & $\wcode{031B|S}\,[2]$\\
$2$ & $\wcode{0120|-}\,[4]$ & $\wcode{0121|S}\,[4]$ & $\wcode{002S|S}\,[4]$ & $\wcode{012O|3}\,[4]$ & $\wcode{432B|B}\,[2]$\\
$3$ & $\wcode{0030|-}\,[4]$ & $\wcode{0031|S}\,[4]$ & $\wcode{003S|S}\,[2]$ & $\wcode{013O|B}\,[4]$ & $\wcode{633B|3}\,[1]$\\
\bottomrule
\end{tabular*}
\end{table}
\FloatBarrier
\begin{proof}
\emph{Lower bounds.}
A scalar in $\GG$ is real. Through size two $\GG=\mathcal J=\US$,
and through size three $\mathcal J\subseteq\UA=\US$
by \cref{prop:UA-position}. In the latter range $j=2$ forces
$e=3$ by \cref{prop:gi-ej-full}, hence $u=\bothdepth$.
Finally $u=1$ or $u=\cirdepth$ forces $j\geq1$ through size five by
\cref{prop:quaternion-adjoint-through-five}.

\emph{Existing witnesses.}
The scalar $[1]$ gives the last cell. The four size-two entries
in row order are $B_3$, \hyperref[ex:aux-G6]{$G(6)$},
\hyperref[ex:aux-L2]{$L_2$} and $B_7$, with $B_i$ as in
\cref{tab:optimal-separators}. For size three use
\eqref{eq:junction-four-exterior}, \eqref{eq:junction-singleton-U}
and \cref{ex:short-orbit-words}. The size-four entries in the
$u=0$ column follow from \eqref{eq:gi-jv-four} and
\eqref{eq:junction-singleton-J}. For the other size-four
entries with earlier certificates use \eqref{eq:diamond-U-parent},
\eqref{eq:gi-ej-four}, \eqref{eq:intersection-four-obstruction}
and $B_{14}$ of \cref{tab:optimal-separators}.

\emph{The remaining three size-four cells.}
Write $A=L_4=\wmat{013O|B}$ and $B=\wmat{012O|3}$ from
\eqref{eq:UA-minus-without-plus} and \eqref{eq:intersection-four-obstruction}.
Put $z=(3+4\mathrm i)/5$, $D=\diag(z,z^*,1,1)$ and
$E=\diag(z,z,1,1)$. Define
\begin{equation}
 \begin{aligned}
 C_1&=\wmat{011O|S}=DAD^\dagger,\\
 C_2&=\wmat{0031|S}=EAE^\dagger,\\
 C_3&=\wmat{0121|S}=EBE^\dagger .
 \end{aligned}
 \label{eq:gi-ju-four}
\end{equation}
For both $A$ and $B$ the antiunitary coefficient is uniquely
$\Omega_4$ up to phase. For $A$ this is
\cref{prop:skew-union-thresholds}. For $B$ the computations in
\eqref{eq:intersection-four-obstruction} apply to complex
coefficients as well, since the matched adjoint equation
separates the real and imaginary parts of $B$. Equivalently
its Hermitian part forces a commuting unitary to be block
diagonal, and the three blocks $Z,Z,F$ of the imaginary part
force it to be scalar. It follows for each matrix that all
unitary adjoint coefficients also agree up to phase, since the
quotient of two would be a commuting unitary. Their generators
are $\diag(F,-F)$ and $\Omega_4$, respectively.

Conjugating by $D$ preserves $\Omega_4$ under congruence and
gives the first adjoint block upper entry $z^2$ under similarity,
with second block unchanged. Thus $C_1$ has $u=\cirdepth$ and
$j=1$. Conjugating by $E$ replaces the antiunitary generator
by $\diag(z^2J_0,J_0)$ and leaves both adjoint generators
unchanged. This gives $u=1$ with $j=3,2$ respectively.
In all three cases the spectrum is nonreal and the two unitary
tests imply $\VT=\VS$ in this size. The orthogonal product rule
excludes $\VO$, since precisely one of $\JO,\UO$ holds.

For completeness the real conjugation spaces for $C_1,C_2,C_3$
are respectively
\[
 \R\Omega_4,\qquad \{0\},\qquad
 \R R,\quad R=\begin{pmatrix}
 0&25&32&-8\\55&0&56&32\\-32&-8&-40&-15\\56&-32&15&40
 \end{pmatrix},\qquad R^2=-97I_4 .
\]
Here is an exact rank check. Write $25C_k=X+\mathrm iY$ with
real $X,Y$. Substitution verifies the displayed generators.
List the entries of $XS-SX$ and then $YS+SY$ in row order, using
row order also for the unknowns of $S$. In the resulting integral
$32\times16$ coefficient matrix the following square minors
have the indicated determinants modulo $101$. Write $[m]=\{1,\ldots,m\}$.
\[
 \begin{array}{cclc}
 k & \text{rows} & \text{columns} & \det\bmod 101\\ \hline
 1 &[12]\cup\{17,18,19\} &[14]\cup\{16\}&1\\
 2 &[12]\cup\{17,19,20,23\} &[16]&51\\
 3 &[8]\cup\{17,19,20,22,23,24,25\} &[15]&75
 \end{array}
\]
Thus the three nullities are at most $1,0,1$, proving the claims
and $e=1,0,1$, respectively.

\emph{The two size-six cells.}
Use $K_6=\wmat{010O|-}$ from \cref{ex:UA-six-outside-J} and
$\wmat{0001|-}=D_6K_6D_6^\dagger$ with
$D_6=\diag(1,\mathrm i,1,1,1,1)$.
The unique antiunitary coefficient up to phase changes from
$\Omega_6$ to $\diag(\mathrm iJ_0,J_0,J_0)$, losing reality
up to phase. The imaginary part of the second matrix has
trace of its cube equal to $-6$, excluding $\EE$.
Both matrices lie outside $\mathcal J$, hence outside $\VT$
by \eqref{eq:UA-J-UET-intersection}. Disjoint real scalar
extensions preserve every entry of the table.
\end{proof}

Thus for each $\mathcal A\in\{\mathcal J,\JO,\JS\}$ the union of
the middle arms exhausts $\mathcal A\cap\UA$ exactly through size
three. From size four $\wmat{0031|S}$ witnesses the difference
for all three inclusive rows.
To read the endpoint $\PTO$ inside the double frame, retain
only $e=3$. Already in size two
$\wmat{013B|B}\in\JS\cap\US\cap\UO$ lies outside $\PTO$,
so the extra test matters on all three inclusive rows.

\subsection{Adjoint and transpose symmetries \texorpdfstring{$(j,v)$}{(j,v)}}
\label{sec:gi-jv-full}
The $(j,v)$ grid uses the same adjoint rows. Compare the parent
and orthogonal columns with the corresponding columns for $(j,u)$.
The Hermitian endpoint is again selected by $s\geq5$.
\begin{center}\small
\renewcommand{\arraystretch}{1.28}
\begin{tabular*}{.94\linewidth}{@{\extracolsep{\fill}}lccccc@{}}
\toprule
$\cap$ & $\VT$ & $\VS\cup\VO$ & $\CSym$ & $\VS$ & $\VO$\\\midrule
$\mathcal J$ & $\loc{0010|1}$ & $\loc{0010|2}$ & $\loc{0010|3}$ & $\loc{0010|S}$ & $\loc{0010|O}$\\
$\JO$ & $\loc{0020|1}$ & $\loc{0020|2}$ & $\loc{0020|3}$ & $\loc{0020|S}$ & $\loc{0020|O}$\\
$\JS$ & $\loc{0030|1}$ & $\loc{0030|2}$ & $\loc{0030|3}$ & $\loc{0030|S}$ & $\loc{0030|O}$\\
$\HH$ & $\HH$ & $\HH$ & $\RSym$ & $\HH$ & $\loc{5100|.}$\\
\bottomrule
\end{tabular*}
\end{center}

For $\mathcal A=\mathcal J,\JO,\JS$ the three inclusive levels on the
transpose branch are
\[
 \mathcal A\cap\VT\supseteq
 (\mathcal A\cap\VS)\cup(\mathcal A\cap\VO)
 \supseteq\mathcal A\cap\CSym .
\]
On each row the first set is $\mathcal A\cap\UA$ by
\eqref{eq:UA-J-UET-intersection}. On the $\JO,\JS$ rows the
orthogonal term in the middle is $\mathcal A\cap\UO$, by the
orthogonal product rule of \cref{sec:intertwiner-comparison}.
The endpoint identities are
\begin{align*}
 \mathcal J\cap\CSym&=\JO\cap\CSym=\EE\cap\CSym,\\
 \JS\cap\CSym&=\PTO\cap\CSym=\US\cap\CSym
\end{align*}
by \eqref{eq:ER-symmetric-identity}, \eqref{eq:symmetric-PT-orthogonal}
and \eqref{eq:symmetric-US-parity}. Thus a complex-symmetric matrix
can distinguish the two orthogonal adjoint tests, but can never
separate $\mathcal J$ from $\JO$.

\FloatBarrier
\Needspace{44\baselineskip}
\paragraph{The adjoint chain and both transpose arms.}
\Cref{fig:Euler-J-V} resolves the full $(j,v)$ pair in $\GG$.
In (a) and (b) $\VO$ is the region between the two dashed blue
circles. The green discs together mark $\CSym\cap\GG$. They skip
$\mathcal J\setminus\JO$, since on $\CSym$ the $\mathcal J$ and
$\JO$ tests agree.
\begin{figure}[!htbp]\centering
{\small \armkey{J}{$\mathcal J$}\quad
\armkey{JO}{$\JO$}\quad
\armkey{JS}{$\JS$}\quad
\armkey{VT}{$\VT$}\quad
\armkey{VS}{$\VS$}\quad
\armkey{VO}{$\VO$}\quad
\armkey{CSym}{$\CSym$}\par}\medskip
\begin{minipage}[t]{.49\linewidth}\centering\small
\textbf{(a)}~$n=2$\enspace\textcolor{inkblue}{$\mathcal J=\GG\subseteq\VS=\VT$}\par\smallskip
\begin{tikzpicture}[x=0.827cm,y=0.827cm]
\draw[rounded corners=4pt,draw=inkblue!55,line width=.55pt] (-4.5,-3.45) rectangle (4.5,3.45);
\path[armJOline,fill=armJO,fill opacity=0.06] (0,0) circle (2.15);
\path[armJSline,fill=armJS,fill opacity=0.06] (0,0) circle (1.45);
\path[armVOline,fill=armVO,fill opacity=0.108] (0,0) circle (2.85);
\path[armVOline,fill=white,fill opacity=0.62] (0.55,0) circle (0.57);
\path[armCSymline,fill=armCSym,fill opacity=0.22] (-0.83,0) circle (0.47);
\node[minimum] at (-3.349,-2.198) {$2$};
\node[minimum] at (1.509,-1.993) {$2$};
\node[minimum] at (-1.764,-0.358) {$2$};
\node[minimum] at (-0.179,0.869) {$2$};
\node[minimum] at (0.537,0) {$2$};
\node[minimum] at (-0.844,0) {$1$};
\EulerTag{\JO}{-3.43,1.42}{-1.97909,0.84007}
\EulerTag{\JS}{-2.75,2.29}{-0.93204,1.11076}
\EulerTag{\VO}{1.96,1.55}{2.27611,1.71517}
\EulerLink{0.87694,0.46692}
\EulerTag{\CSym}{-2.61,-2.24}{-1.13211,-0.36004}
\end{tikzpicture}\end{minipage}\hfill
\begin{minipage}[t]{.49\linewidth}\centering\small
\textbf{(b)}~$n=3$\enspace\textcolor{inkblue}{$\VT=\VS$}\par\smallskip
\begin{tikzpicture}[x=0.827cm,y=0.827cm]
\draw[rounded corners=4pt,draw=inkblue!55,line width=.55pt] (-4.5,-3.45) rectangle (4.5,3.45);
\path[armVSline,fill=armVS,fill opacity=0.105] (0,0) circle (3);
\path[armJline,fill=armJ,fill opacity=0.065] (-0.56,0) circle (2.24);
\path[armJOline,fill=armJO,fill opacity=0.06] (-0.56,0) circle (1.62);
\path[armJSline,fill=armJS,fill opacity=0.06] (-0.56,0) circle (1.1);
\path[armVOline,fill=armVO,fill opacity=0.108] (-0.04,0) circle (2.36);
\path[armVOline,fill=white,fill opacity=0.62] (-0.21,0) circle (0.5);
\path[armCSymline,fill=armCSym,fill opacity=0.22] (-1.16,0) circle (0.35);
\path[armCSymline,fill=armCSym,fill opacity=0.22] (2,0) circle (0.24);
\node[minimum] at (-3.78,2.68) {$3$};
\node[minimum] at (2.634,-0.358) {$3$};
\node[minimum] at (1.918,-0.613) {$3$};
\node[minimum] at (1.355,-0.256) {$2$};
\node[minimum] at (-2.582,-0.256) {$2$};
\node[minimum] at (-1.457,-1.022) {$2$};
\node[minimum] at (-0.793,-0.664) {$2$};
\node[minimum] at (-0.23,0) {$2$};
\node[minimum] at (-1.151,0) {$1$};
\node[minimum] at (2.02,0) {$3$};
\EulerTag{\VS}{-2.14,-2.92}{-1.76336,-2.42705}
\EulerTag{\mathcal J}{-3.67,1.19}{-2.59013,0.94666}
\EulerTag{\JO}{-2.82,2.34}{-1.60132,1.24099}
\EulerTag{\JS}{-0.38,2.68}{-0.63673,1.09732}
\EulerTag{\VO}{0.68,1.47}{1.06795,2.08376}
\EulerLink{0.131,0.36568}
\EulerTag{\CSym}{-3.48,-1.54}{-1.44316,-0.20572}
\EulerTag{\CSym}{3.48,1.24}{2.16971,0.16971}
\end{tikzpicture}\end{minipage}\par\medskip
\begin{minipage}[t]{.49\linewidth}\centering\small
\textbf{(c)}~$4\leq n\leq 7$\enspace\textcolor{inkblue}{$\VT=\VS$}\par\smallskip
\begin{tikzpicture}[x=0.827cm,y=0.827cm]
\draw[rounded corners=4pt,draw=inkblue!55,line width=.55pt] (-4.5,-3.45) rectangle (4.5,3.45);
\path[armJline,fill=armJ,fill opacity=0.065] (-1,0) circle (3);
\path[armJOline,fill=armJO,fill opacity=0.06] (-1,0) circle (2.25);
\path[armJSline,fill=armJS,fill opacity=0.06] (-1,0) circle (1.5);
\path[armVSline,fill=armVS,fill opacity=0.105] (1,0) circle (3);
\path[armVOline,fill=armVO,fill opacity=0.108] (1,0) circle (2.4);
\path[armCSymline,fill=armCSym,fill opacity=0.22] (0.5,0) circle (0.5);
\path[armCSymline,fill=armCSym,fill opacity=0.22] (2.55,0) circle (0.35);
\node[minimum] at (-3.78,2.68) {$3$};
\node[minimum] at (-3.605,-0.307) {$4$};
\node[minimum] at (3.656,-0.46) {$3$};
\node[minimum] at (-0.128,-2.453) {$2$};
\node[minimum] at (1.611,-0.256) {$2$};
\node[minimum] at (2.48,-0.971) {$3$};
\node[minimum] at (-2.838,-0.358) {$4$};
\node[minimum] at (-0.946,-1.891) {$4$};
\node[minimum] at (0.639,-0.92) {$2$};
\node[minimum] at (-1.713,0) {$2$};
\node[minimum] at (-0.69,-0.153) {$2$};
\node[minimum] at (-2.224,0) {$4$};
\node[minimum] at (0.23,0) {$1$};
\node[minimum] at (0.741,0) {$4$};
\node[minimum] at (2.531,0) {$3$};
\node[minimum] at (-0.946,1.891) {$4$};
\node[minimum] at (-0.128,2.453) {$2$};
\EulerTag{\mathcal J}{-3.98,1.83}{-3.71892,1.26785}
\EulerTag{\JO}{-3.8,-2.2}{-2.77302,-1.38524}
\EulerTag{\JS}{-2.63,2.06}{-2.06066,1.06066}
\EulerTag{\VS}{3.94,2.06}{3.5715,1.54511}
\EulerTag{\VO}{3.74,-2.31}{3.01281,-1.30713}
\EulerTag{\CSym}{0.61,1.04}{0.58682,0.4924}
\EulerTag{\CSym}{3.99,1.14}{2.8101,0.2342}
\end{tikzpicture}\end{minipage}\hfill
\begin{minipage}[t]{.49\linewidth}\centering\small
\textbf{(d)}~$n\geq 8$\par\smallskip
\begin{tikzpicture}[x=0.827cm,y=0.827cm]
\draw[rounded corners=4pt,draw=inkblue!55,line width=.55pt] (-4.5,-3.45) rectangle (4.5,3.45);
\path[armJline,fill=armJ,fill opacity=0.065] (-1,0) circle (3);
\path[armJOline,fill=armJO,fill opacity=0.06] (-1,0) circle (2.25);
\path[armJSline,fill=armJS,fill opacity=0.06] (-1,0) circle (1.5);
\path[armVTline,fill=armVT,fill opacity=0.055] (1,0) circle (3);
\path[armVSline,fill=armVS,fill opacity=0.105] (1,0.55) circle (2.13);
\path[armVOline,fill=armVO,fill opacity=0.108] (1,-0.55) circle (2.13);
\path[armCSymline,fill=armCSym,fill opacity=0.22] (0.5,0) circle (0.5);
\path[armCSymline,fill=armCSym,fill opacity=0.22] (2.55,0) circle (0.35);
\node[minimum] at (-3.78,2.68) {$3$};
\node[minimum] at (-3.605,-0.307) {$4$};
\node[minimum] at (3.554,0) {$8$};
\node[minimum] at (-0.435,-2.402) {$8$};
\node[minimum] at (1.969,-1.891) {$8$};
\node[minimum] at (0.639,-2.044) {$8$};
\node[minimum] at (-2.838,-0.358) {$4$};
\node[minimum] at (-1.048,-1.789) {$8$};
\node[minimum] at (-0.179,-1.687) {$8$};
\node[minimum] at (0.639,-0.92) {$2$};
\node[minimum] at (1.611,-0.256) {$2$};
\node[minimum] at (-1.509,0) {$8$};
\node[minimum] at (-0.741,-1.124) {$8$};
\node[minimum] at (2.276,-0.664) {$3$};
\node[minimum] at (-2.224,0) {$4$};
\node[minimum] at (-0.537,0) {$2$};
\node[minimum] at (0.23,0) {$1$};
\node[minimum] at (0.741,0) {$4$};
\node[minimum] at (2.531,0) {$3$};
\node[minimum] at (-0.741,1.124) {$2$};
\node[minimum] at (1.969,1.891) {$3$};
\node[minimum] at (-0.179,1.687) {$4$};
\node[minimum] at (-1.048,1.789) {$8$};
\node[minimum] at (0.639,2.044) {$2$};
\node[minimum] at (-0.435,2.402) {$8$};
\EulerTag{\mathcal J}{-3.98,1.83}{-3.71892,1.26785}
\EulerTag{\JO}{-3.8,-2.2}{-2.77302,-1.38524}
\EulerTag{\JS}{-2.63,2.06}{-2.06066,1.06066}
\EulerTag{\VT}{3.94,2.06}{3.5715,1.54511}
\EulerTag{\VS}{2.87,2.98}{2.25198,2.27321}
\EulerTag{\VO}{3.74,-2.31}{2.78637,-1.71008}
\EulerTag{\CSym}{0.61,1.04}{0.58682,0.4924}
\EulerTag{\CSym}{3.99,1.14}{2.8101,0.2342}
\end{tikzpicture}\end{minipage}
\caption[The adjoint chain and the transpose arms]{Adjoint and transpose tests in $\GG$.
Numbers give minimum sizes. The green region first reaches
$\JO\setminus\JS$ in (c). In (d) both choices of $\VO$ occur
outside $\VS$ within $\VT$ at every adjoint depth.
See \cref{tab:gi-jv-table}.}
\label{fig:Euler-J-V}
\end{figure}
\FloatBarrier

At sizes two and three, $\mathcal J\subseteq\VS$.
Thus $\mathcal J\cap\VS$ fills $\GG$ at two and equals
$\mathcal J\subsetneq\GG\cap\VS$ at three. The witness
$\wmat{3000|3}$ from \eqref{eq:symmetric-Q-outside-PT-three}
lies in $\QQ\cap\CSym$ outside $\mathcal J$ at three.
The orthogonal arms behave differently. Through size three,
\cref{prop:gi-ej-full} gives $\JO\setminus\JS\subseteq\PTO$.
In particular this layer lies in $\UO$ and the orthogonal
product rule then puts it in $\VO$ as well. This accounts for
the $\JO\setminus\JS$ layer in panels (a)
and (b) of \cref{fig:Euler-J-U,fig:Euler-J-V}.

\begin{proposition}[Exact adjoint and transpose depths]
\label{prop:gi-jv-depths}
Inside $\GG$ the numbers of pairs $(j,v)$ are $1,6,10,15,23$
for $n=1,2,3,4$--$7,\geq8$, respectively. The only pair
excluded in all dimensions is $(1,3)$.
\Cref{tab:gi-jv-table} gives their first sizes. Each pair persists
in every larger size.
\end{proposition}

\begin{table}[!htbp]
\centering\footnotesize
\caption{Exact $(j,v)$ in $\GG$. Each code identifies one witness
and the bracket gives the minimum size for the two displayed
depths. The dash denotes an impossible pair.}
\label{tab:gi-jv-table}
\setlength{\tabcolsep}{2pt}\renewcommand{\arraystretch}{1.55}
\begin{tabular*}{\linewidth}{@{\extracolsep{\fill}}ccccccc@{}}
\toprule
$j\backslash v$ & $\varnothing$ & $1$ & $\sqdepth$ & $\cirdepth$ & $\bothdepth$ & $3$\\\midrule
$0$ & $\wcode{130B|-}\,[3]$ & $\wcode{0000|1}\,[8]$ & $\wcode{3200|S}\,[3]$ & $\wcode{0000|O}\,[8]$ & $\wcode{4200|B}\,[3]$ & $\wcode{3000|3}\,[3]$\\
$1$ & $\wcode{0010|-}\,[4]$ & $\wcode{031B|1}\,[8]$ & $\wcode{031B|S}\,[2]$ & $\wcode{001S|O}\,[8]$ & $\wcode{201S|B}\,[2]$ & ---\\
$2$ & $\wcode{0120|-}\,[4]$ & $\wcode{002S|1}\,[8]$ & $\wcode{002S|S}\,[4]$ & $\wcode{032B|O}\,[8]$ & $\wcode{432B|B}\,[2]$ & $\wcode{012O|3}\,[4]$\\
$3$ & $\wcode{0030|-}\,[4]$ & $\wcode{003S|1}\,[8]$ & $\wcode{003S|S}\,[2]$ & $\wcode{033B|O}\,[8]$ & $\wcode{233B|B}\,[2]$ & $\wcode{633B|3}\,[1]$\\
\bottomrule
\end{tabular*}
\end{table}
\FloatBarrier
\begin{proof}
\emph{Lower bounds.}
The endpoint identity rules out $(1,3)$ and
\cref{prop:expanded-intersection-identities} excludes $(2,3)$
through size three. In size one only $(3,3)$ is possible.
Through size two $\GG=\mathcal J$ and through size three
$\mathcal J\subseteq\VS$ by \cref{thm:hierarchy-complete}.
Through size seven $\VT=\VS$ by \cref{prop:diamond-V}.

One further restriction is needed for $(2,\sqdepth)$.
Through size three $\JO\setminus\JS\subseteq\PTO$
by \cref{prop:gi-ej-full}. Thus $A\in\JO\cap\UO$ and the
orthogonal product rule gives $A\in\VO$, excluding this pair.

\emph{Witnesses already established.}
The scalar $[1]$ supplies the last cell. At size two use
\hyperref[ex:aux-G6]{$G(6)$} and $B_3$ for $j=1$,
\hyperref[ex:aux-L2]{$L_2$} for $j=2$, and $B_7$ and
$N_2=\wmat{233B|B}$ for $j=3$. See
\cref{tab:optimal-separators,prop:diamond-V}.
At size three the four entries, in column order, use
$B_{11}$, the \hyperref[ex:aux-oblique]{triangular PT example}
of \eqref{eq:UA-PT-separation-three},
\eqref{eq:H-neighbour-three} and \eqref{eq:symmetric-Q-outside-PT-three}.
The complex-symmetric obstruction is \eqref{eq:intersection-four-obstruction}.
For $(2,\sqdepth)$ use the disjoint sum $\wmat{002S|S}$ from
\eqref{eq:gi-ej-four}.

\emph{Three adjoint depths outside $\VT$.}
Take $A=\wmat{0030|-}$ and $M=\diag(I_2,-I_2)$ from
\eqref{eq:junction-singleton-J}. Every unitary adjoint witness is
a phase times $M$. Indeed, the simple diagonal Hermitian part
forces diagonality, and each of the four nonzero off-block
couplings forces opposite signs across that edge.
Set
\begin{equation}
 \begin{gathered}
 Q=\frac1{\sqrt2}\begin{pmatrix}I_2&I_2\\
            \mathrm iI_2&-\mathrm iI_2\end{pmatrix},\qquad
 B=\wmat{0120|-}=QAQ^\dagger,\\
 C=\wmat{0010|-}=\Phi_4 B\Phi_4^\dagger .
 \end{gathered}
 \label{eq:gi-jv-four}
\end{equation}
Unitary similarity preserves the spectrum and both parent tests
$\UA,\VT$, which fail here. Since
$QMQ^\dagger=-\mathrm i(J_0\otimes I_2)$, the only unitary
adjoint coefficients of $B$ are phases times a real skew matrix,
giving $j=2$. Conjugating this coefficient by $\Phi_4$ changes
the phase on just one of its two coordinate pairs. No overall
phase then makes it real, giving $j=1$ for $C$.

For the real conjugation digit, $\operatorname{Re}B=\diag(2,3,2,3)$.
In coordinate order $(1,3,2,4)$ an intertwiner must have form
$S_1\oplus S_2$, and the imaginary part has diagonal blocks
$\left(\begin{smallmatrix}2&1\\-1&-2\end{smallmatrix}\right)$,
$\left(\begin{smallmatrix}0&-1\\-3&0\end{smallmatrix}\right)$
and both off-diagonal blocks $2Z$.
Thus $S_2=-ZS_1Z$. Anticommuting with both diagonal blocks then
gives precisely the multiples, in the original order, of
\[
 S=\begin{pmatrix} Z&I_2\\-3I_2&-Z\end{pmatrix},
 \qquad S^2=-2I_4 .
\]
This gives $e=1$ for $B$. For $C$,
$\tr((\operatorname{Im} C)^3)=-24$ excludes $e\geq1$,
since a real conjugation witness must reverse the imaginary part.

\emph{The two columns opening at eight.}
Use \eqref{eq:gi-ev-eight} for $j=0$,
\eqref{eq:diamond-V-parent} for $(1,1)$,
$L_8=\wmat{032B|O}$ for $(2,\cirdepth)$, and
\eqref{eq:H-neighbour-phases} for $(3,\cirdepth)$.
For the other three cells set $z=(3+4\mathrm i)/5$ and
\begin{equation}
 \begin{aligned}
 D_1&=\diag(z,z^*,\mathrm i,-\mathrm i,I_4),
 &D_2&=\diag(z,z,\mathrm i,\mathrm i,I_4),\\
 D_3&=D_2(I_4\otimes\diag(1,\mathrm i)),
 &T_k&=D_kL_8D_k^\dagger,\\
 T_1&=\wmat{001S|O},\qquad T_2=\wmat{002S|1},
 &T_3&=\wmat{003S|1}.
 \end{aligned}
 \label{eq:gi-jv-twists}
\end{equation}
For real $L_8$ the unitary transpose and adjoint coefficients
coincide and are precisely the phases times $\Omega_8$ by
\cref{prop:skew-union-thresholds}. For $T_k$ their generators are
$D_k\Omega_8D_k^{\mathsf T}$ and $D_k\Omega_8D_k^\dagger$,
respectively. In a coordinate pair with phases $a,b$, congruence
gives $abJ_0$ and similarity gives upper and lower entries
$ab^*,-ba^*$. Hence only $D_1$ preserves a real transpose witness
up to phase. All three transpose coefficients remain skew.
The adjoint generators are, respectively, nonreal up to every
phase, real skew, and a phase times $I_4\otimes F$. This proves
the three $(j,v)$ assignments.

Finally $T_k$ admits the symmetric antiunitary coefficient
$D_kD_k^{\mathsf T}$ because $L_8$ is real. Writing
$T_k=X_k+\mathrm iY_k$ with $X_k,Y_k$ real as in
\eqref{eq:real-imag}, direct multiplication gives
\[
 625\bigl(\tr(X_k^2Y_k^2X_kY_k)\bigr)_{k=1}^3
   =(-88368,-2208,-5544).
\]
Every trace here would vanish under simultaneous similarity
$(X_k,Y_k)\mapsto(X_k,-Y_k)$. Thus $e=0$ and $u=\sqdepth$.
The nonreal spectrum of $L_8$ is unchanged. All witnesses extend
by distinct disjoint real scalars as in \cref{thm:hierarchy-complete}.
\end{proof}

\paragraph{Reading the three levels and the Hermitian endpoint.}
On each of $\mathcal J,\JO,\JS$ the union of the middle arms
fills the parent intersection exactly through size seven. From
eight on, both arms contribute separately and the parent still
has a region outside their union. These statements follow by
taking the appropriate rows of \cref{tab:gi-jv-table}.
On the Hermitian subclass the spectral theorem supplies $\VS$,
and $A^{\mathsf T}=A^*$ gives
\[
 \HH\cap\VT=\HH\cap(\VS\cup\VO)=\HH,\qquad
 \HH\cap\VO=\HH\cap\UO=\HH\cap\EE,\qquad
 \HH\cap\CSym=\RSym .
\]
Here $v=3,\bothdepth,\sqdepth$ start at sizes $1,2,3$,
respectively. Use $[1]$ and the matrices $B_5,B_{10}$ from
\cref{tab:optimal-separators}. Through size two
$\HH\subseteq\PTO\subseteq\UO$ forces $\HH\subseteq\VO$,
and every Hermitian scalar is real.
The orthogonal term
equals $\HH\cap\PTO$ through size seven and first exceeds it at
eight by \cref{thm:ER-H-seven-collapse,ex:ER-H-eight}.

\subsection{Antiunitary and transpose symmetries \texorpdfstring{$(u,v)$}{(u,v)}}
\label{sec:gi-uv-full}
The last pair $(u,v)$ compares the two diamonds.
At the parent and orthogonal levels, the product rules in
\cref{sec:intertwiner-comparison} give
\[
 \UA\cap\VT=\UA\cap\mathcal J=\mathcal J\cap\VT,\qquad
 \UO\cap\VO=\UO\cap\JO=\JO\cap\VO .
\]
For $n=2,3$ both parents equal their symmetric arms. Since
$\mathcal J\subseteq\UA$ in these sizes, the first identity gives
$\UA\cap\VT=\US\cap\VS=\mathcal J$. This fills $\GG$ at two
and is proper in $\UA$ at three.
The middle levels use a different rule. Their intersection is the union
of the four intersections obtained by selecting one arm on each side.
For clarity the grid gives the three levels first, then the tests
for each arm. The $\PTO$ row imposes $e=3$.
\begin{center}\small
\renewcommand{\arraystretch}{1.3}
\begin{tabular*}{.95\linewidth}{@{\extracolsep{\fill}}lccccc@{}}
\toprule
$\cap$ & $\VT$ & $\VS\cup\VO$ & $\CSym$ & $\VS$ & $\VO$\\\midrule
$\UA$ & $\loc{0001|1}$ & $\loc{0001|2}$ & $\loc{0001|3}$ & $\loc{0001|S}$ & $\loc{0001|O}$\\
$\US\cup\UO$ & $\loc{0002|1}$ & $\loc{0002|2}$ & $\loc{0002|3}$ & $\loc{0002|S}$ & $\loc{0002|O}$\\
$\PTO$ & $\loc{0300|1}$ & $\loc{0300|2}$ & $\loc{0300|3}$ & $\loc{0300|S}$ & $\loc{0300|O}$\\\midrule
$\US$ & $\loc{000S|1}$ & $\loc{000S|2}$ & $\loc{000S|3}$ & $\loc{000S|S}$ & $\loc{000S|O}$\\
$\UO$ & $\loc{000O|1}$ & $\loc{000O|2}$ & $\loc{000O|3}$ & $\loc{000O|S}$ & $\loc{000O|O}$\\
\bottomrule
\end{tabular*}
\end{center}
At $v=3$, the parent and the orthogonal arm give the same
intersection. The symmetric arm gives precisely $\PTO\cap\CSym$
by \eqref{eq:ER-symmetric-identity} and \eqref{eq:symmetric-US-parity}.
These intersections with the two arms agree through size three
and differ from size four by \cref{prop:symmetric-US-parity}.

\begin{figure}[!htbp]\centering
{\small \armkey{US}{$\US$}\quad
\armkey{UO}{$\UO$}\quad
\armkey{VS}{$\VS$}\quad
\armkey{VO}{$\VO$}\par}\medskip
\begin{minipage}[t]{.49\linewidth}\centering\small
\textbf{(a)}~$2\leq n\leq 3$\enspace\textcolor{inkblue}{$\US,\VS\text{ fill the frame}$}\par\smallskip
\begin{tikzpicture}[x=0.827cm,y=0.827cm]
\draw[rounded corners=4pt,draw=inkblue!55,line width=.55pt] (-4.5,-3.45) rectangle (4.5,3.45);
\path[armUOline,fill=armUO,fill opacity=0.126] (-1.1,0) circle (2.45);
\path[armVOline,fill=armVO,fill opacity=0.108] (1.1,0) circle (2.45);
\node[minimum] at (-3.35,2.49) {$2$};
\node[minimum] at (-2.429,-0.256) {$2$};
\node[minimum] at (2.429,-0.256) {$2$};
\node[minimum] at (0,0) {$1$};
\node[font=\small] at (-2.32,0.59) {$\UO$};
\node[font=\small] at (2.32,0.59) {$\VO$};
\end{tikzpicture}\end{minipage}\hfill
\begin{minipage}[t]{.49\linewidth}\centering\small
\textbf{(b)}~$4\leq n\leq 7$\enspace\textcolor{inkblue}{$\VS\text{ fills the frame}$}\par\smallskip
\begin{tikzpicture}[x=0.827cm,y=0.827cm]
\draw[rounded corners=4pt,draw=inkblue!55,line width=.55pt] (-4.5,-3.45) rectangle (4.5,3.45);
\path[armUSline,fill=armUS,fill opacity=0.123] (-1.18,-0.58) circle (2.26);
\path[armUOline,fill=armUO,fill opacity=0.126] (0,0.88) circle (2.26);
\path[armVOline,fill=armVO,fill opacity=0.108] (1.18,-0.58) circle (2.26);
\node[minimum] at (3.247,2.198) {$4$};
\node[minimum] at (-1.969,-1.636) {$2$};
\node[minimum] at (1.969,-1.636) {$4$};
\node[minimum] at (-0.026,-1.891) {$2$};
\node[minimum] at (-0.026,-0.307) {$1$};
\node[minimum] at (-1.509,0.818) {$2$};
\node[minimum] at (1.509,0.818) {$4$};
\node[minimum] at (-0.026,2.3) {$4$};
\node[font=\small] at (-2.52,-0.79) {$\US$};
\node[font=\small] at (0,1.72) {$\UO$};
\node[font=\small] at (2.52,-0.79) {$\VO$};
\end{tikzpicture}\end{minipage}\par\medskip
\begin{minipage}[t]{.49\linewidth}\centering\small
\textbf{(c)}~$8\leq n\leq 9$\par\smallskip
\begin{tikzpicture}[x=0.827cm,y=0.827cm]
\draw[rounded corners=4pt,draw=inkblue!55,line width=.55pt,fill=armVS!10!armUS!7!white] (-4.5,-3.45) rectangle (4.5,3.45);
\path[armUSline,fill=armVS!11,fill opacity=1] (2.14,0) circle (1.78);
\path[armVSline,fill=armUS!11,fill opacity=1] (-2.14,0) circle (1.78);
\path[armUOline,fill=armUO,fill opacity=0.126] (0,0.65) circle (2.51);
\path[armVOline,fill=armVO,fill opacity=0.108] (0,-0.65) circle (2.51);
\node[minimum] at (-3.452,2.453) {$2$};
\node[minimum] at (-0.128,-2.504) {$2$};
\node[minimum] at (0,0) {$1$};
\node[minimum] at (-3.196,0) {$8$};
\node[minimum] at (-2.02,-1.38) {$8$};
\node[minimum] at (2.02,-1.38) {$4$};
\node[minimum] at (3.196,0) {$4$};
\node[minimum] at (-1.355,0) {$8$};
\node[minimum] at (1.355,0) {$4$};
\node[minimum] at (-2.02,1.38) {$8$};
\node[minimum] at (2.02,1.38) {$4$};
\node[minimum] at (-0.128,2.504) {$2$};
\EulerTag{\mathcal F\setminus\US}{3.6,-2.04}{3.44181,-1.21396}
\EulerTag{\mathcal F\setminus\VS}{-3.6,-2.04}{-3.44181,-1.21396}
\EulerTag{\UO}{2.53,2.82}{1.77484,2.42484}
\EulerTag{\VO}{-2.25,-2.91}{-1.77484,-2.42484}
\end{tikzpicture}\end{minipage}\hfill
\begin{minipage}[t]{.49\linewidth}\centering\small
\textbf{(d)}~$n\geq 10$\par\smallskip
\begin{tikzpicture}[x=0.827cm,y=0.827cm]
\draw[rounded corners=4pt,draw=inkblue!55,line width=.55pt] (-4.5,-3.45) rectangle (4.5,3.45);
\path[armUSline,fill=armUS,fill opacity=0.123,rotate around={27.502:(-1.1502,-0.4203)}] (-1.1502,-0.4203) ellipse [x radius=1.6614,y radius=2.5347];
\path[armUOline,fill=armUO,fill opacity=0.126,rotate around={-25.2101:(-0.1491,0.24)}] (-0.1491,0.24) ellipse [x radius=1.3206,y radius=2.5773];
\path[armVSline,fill=armVS,fill opacity=0.105,rotate around={-27.502:(1.1502,-0.4203)}] (1.1502,-0.4203) ellipse [x radius=1.6614,y radius=2.5347];
\path[armVOline,fill=armVO,fill opacity=0.108,rotate around={25.2101:(0.1491,0.24)}] (0.1491,0.24) ellipse [x radius=1.3206,y radius=2.5773];
\node[minimum,late] at (3.45,2.51) {$10$};
\node[minimum] at (-2.224,0.767) {$8$};
\node[minimum] at (2.224,0.767) {$4$};
\node[minimum] at (0,-2.249) {$2$};
\node[minimum] at (-1.253,-1.073) {$8$};
\node[minimum] at (1.253,-1.073) {$4$};
\node[minimum] at (-0.435,-1.687) {$2$};
\node[minimum] at (0.435,-1.687) {$2$};
\node[minimum] at (0,-0.767) {$1$};
\node[minimum] at (-0.793,0.664) {$8$};
\node[minimum] at (0.793,0.664) {$4$};
\node[minimum] at (-1.202,1.584) {$8$};
\node[minimum] at (1.202,1.584) {$4$};
\node[minimum,late] at (0,1.738) {$10$};
\node[minimum,late] at (-0.844,2.198) {$10$};
\node[minimum,late] at (0.844,2.198) {$10$};
\EulerTag{\US}{-3.61,-1.71}{-1.93185,-2.12457}
\EulerTag{\UO}{2.47,2.9}{1.39029,2.00675}
\EulerTag{\VS}{3.61,-1.71}{1.93185,-2.12457}
\EulerTag{\VO}{-2.47,2.9}{-1.39029,2.00675}
\end{tikzpicture}\end{minipage}
\caption[The four arms inside the common parent region]{The four arms in $\mathcal F=\UA\cap\VT$.
Numbers give minimum sizes. In (d) each ellipse encloses the
indicated class within $\mathcal F$. The four highlighted regions
fail both symmetric tests. Each choice of the two orthogonal tests
first occurs there at size ten.}
\label{fig:Euler-U-V}
\end{figure}
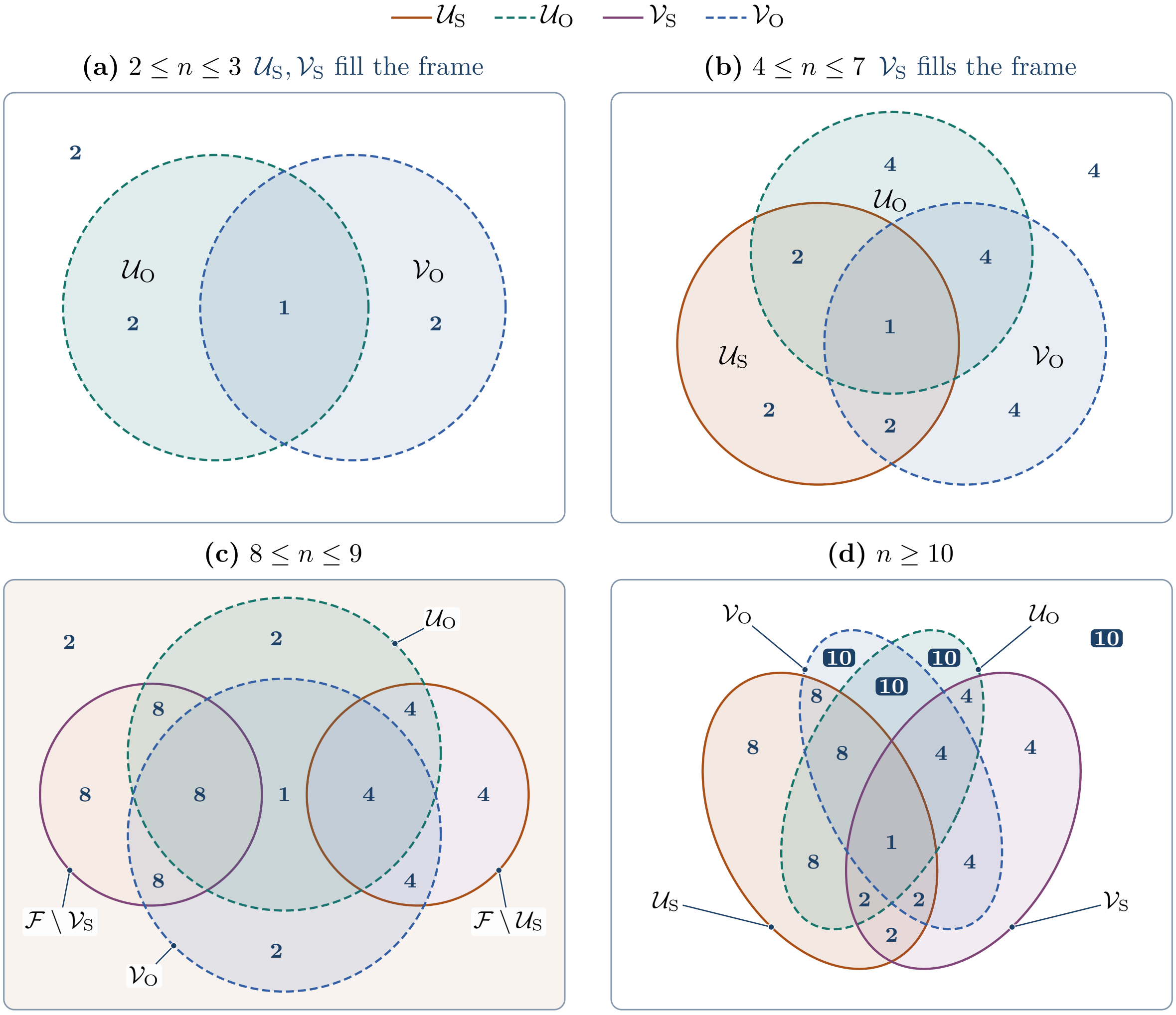

\FloatBarrier
\Needspace{44\baselineskip}
\paragraph{Both diamonds inside their common parent region.}
Set $\mathcal F=\UA\cap\VT$. In \cref{fig:Euler-U-V} we test
$\US,\UO,\VS,\VO$ simultaneously on $\mathcal F$. In (c) the
two solid circles enclose the \emph{failures} of the symmetric
tests, $\mathcal F\setminus\VS$ on the left and
$\mathcal F\setminus\US$ on the right.
\FloatBarrier

\FloatBarrier
\Needspace{19\baselineskip}
\paragraph{The rest of the two-diamond comparison.}
The frame in \cref{fig:Euler-U-V-exterior} is
$\GG\setminus\mathcal F$, empty through size two. Within it
$\UA$ lies on the left and $\VT$ on the right. In (a) each
parent agrees with its symmetric arm. In (b) this still holds
on the right. The region outside both contours first occurs at three.
\begin{figure}[!htbp]\centering
{\small \armkey{UA}{$\UA$}\quad
\armkey{US}{$\US$}\quad
\armkey{UO}{$\UO$}\quad
\armkey{VT}{$\VT$}\quad
\armkey{VS}{$\VS$}\quad
\armkey{VO}{$\VO$}\par}\medskip
\begin{minipage}[t]{.32\linewidth}\centering\small
\textbf{(a)}~$3\leq n\leq 5$\par\smallskip
\begin{tikzpicture}[x=0.546cm,y=0.546cm]
\draw[rounded corners=4pt,draw=inkblue!55,line width=.55pt] (-4.5,-2.575) rectangle (4.5,2.575);
\path[armUSline,fill=armUS,fill opacity=0.123] (-2.19,0) circle (2.01);
\path[armUOline,fill=armUO,fill opacity=0.126] (-2.19,0) circle (1.18);
\path[armVSline,fill=armVS,fill opacity=0.105] (2.19,0) circle (2.01);
\path[armVOline,fill=armVO,fill opacity=0.108] (2.19,0) circle (1.18);
\node[minimum] at (0,1.78) {$3$};
\node[minimum] at (-2.765,1.488) {$3$};
\node[minimum] at (2.765,1.488) {$3$};
\node[minimum] at (-2.193,0) {$3$};
\node[minimum] at (2.193,0) {$3$};
\EulerTag[\scriptsize]{\US}{-3.87,2}{-3.81612,1.18145}
\EulerTag[\scriptsize]{\UO}{-0.75,-2.09}{-1.41585,-0.89056}
\EulerTag[\scriptsize]{\VS}{3.87,2}{3.81612,1.18145}
\EulerTag[\scriptsize]{\VO}{0.75,-2.09}{1.41585,-0.89056}
\end{tikzpicture}\end{minipage}\hfill
\begin{minipage}[t]{.32\linewidth}\centering\small
\textbf{(b)}~$6\leq n\leq 7$\par\smallskip
\begin{tikzpicture}[x=0.546cm,y=0.546cm]
\draw[rounded corners=4pt,draw=inkblue!55,line width=.55pt] (-4.5,-2.575) rectangle (4.5,2.575);
\path[armUAline,fill=armUA,fill opacity=0.055] (-2.19,0) circle (2.01);
\path[armUSline,fill=armUS,fill opacity=0.123] (-2.19,0.52) circle (1.18);
\path[armUOline,fill=armUO,fill opacity=0.126] (-2.19,-0.52) circle (1.18);
\path[armVSline,fill=armVS,fill opacity=0.105] (2.19,0) circle (2.01);
\path[armVOline,fill=armVO,fill opacity=0.108] (2.19,0) circle (1.18);
\node[minimum] at (0,1.78) {$3$};
\node[minimum] at (-0.629,0) {$6$};
\node[minimum] at (2.765,1.488) {$3$};
\node[minimum] at (-2.193,-1.183) {$6$};
\node[minimum] at (2.193,0) {$3$};
\node[minimum] at (-2.193,0) {$3$};
\node[minimum] at (-2.193,1.183) {$3$};
\EulerTag[\scriptsize]{\UA}{-3.87,2}{-3.81612,1.18145}
\EulerTag[\scriptsize]{\US}{-0.75,2.09}{-1.3703,1.36882}
\EulerTag[\scriptsize]{\UO}{-0.75,-2.09}{-1.3703,-1.36882}
\EulerTag[\scriptsize]{\VS}{3.87,2}{3.81612,1.18145}
\EulerTag[\scriptsize]{\VO}{0.75,-2.09}{1.41585,-0.89056}
\end{tikzpicture}\end{minipage}\hfill
\begin{minipage}[t]{.32\linewidth}\centering\small
\textbf{(c)}~$n\geq 8$\par\smallskip
\begin{tikzpicture}[x=0.546cm,y=0.546cm]
\draw[rounded corners=4pt,draw=inkblue!55,line width=.55pt] (-4.5,-2.575) rectangle (4.5,2.575);
\path[armUAline,fill=armUA,fill opacity=0.055] (-2.19,0) circle (2.01);
\path[armUSline,fill=armUS,fill opacity=0.123] (-2.19,0.52) circle (1.18);
\path[armUOline,fill=armUO,fill opacity=0.126] (-2.19,-0.52) circle (1.18);
\path[armVTline,fill=armVT,fill opacity=0.055] (2.19,0) circle (2.01);
\path[armVSline,fill=armVS,fill opacity=0.105] (2.19,0.52) circle (1.18);
\path[armVOline,fill=armVO,fill opacity=0.108] (2.19,-0.52) circle (1.18);
\node[minimum] at (0,1.78) {$3$};
\node[minimum] at (-0.629,0) {$6$};
\node[minimum] at (0.629,0) {$8$};
\node[minimum] at (-2.193,-1.183) {$6$};
\node[minimum] at (2.193,-1.183) {$8$};
\node[minimum] at (-2.193,0) {$3$};
\node[minimum] at (2.193,0) {$3$};
\node[minimum] at (-2.193,1.183) {$3$};
\node[minimum] at (2.193,1.183) {$3$};
\EulerTag[\scriptsize]{\UA}{-3.87,2}{-3.81612,1.18145}
\EulerTag[\scriptsize]{\US}{-0.75,2.09}{-1.3703,1.36882}
\EulerTag[\scriptsize]{\UO}{-0.75,-2.09}{-1.3703,-1.36882}
\EulerTag[\scriptsize]{\VT}{3.87,2}{3.81612,1.18145}
\EulerTag[\scriptsize]{\VS}{0.75,2.09}{1.3703,1.36882}
\EulerTag[\scriptsize]{\VO}{0.75,-2.09}{1.3703,-1.36882}
\end{tikzpicture}\end{minipage}
\caption[The four arms outside the common parent region]{The four arms in $\GG\setminus(\UA\cap\VT)$.
Numbers give minimum sizes. The two new regions at six belong
to $\UA\setminus(\US\cup\VT)$. At eight the corresponding
regions appear in $\VT\setminus(\VS\cup\UA)$ within $\GG$.}
\label{fig:Euler-U-V-exterior}
\end{figure}
\FloatBarrier

\begin{theorem}[Simultaneous positions in the two diamonds]
\label{thm:gi-uv-full}
Inside $\GG$ exactly $28$ of the $30$ pairs $(u,v)$ occur in
some size. The exceptions are $(1,3)$ and $(\sqdepth,3)$.
In particular
\begin{equation}
 (\UA\setminus\US)\cap(\VT\setminus\VS)\ne\varnothing
 \quad\Longleftrightarrow\quad n\geq10 .
 \label{eq:gi-double-skew}
\end{equation}
Equivalently, through size nine,
\[
 \UA\cap\VT=(\US\cap\VT)\cup(\UA\cap\VS),
\]
and the right side is a proper subset thereafter.
From size ten the difference in \eqref{eq:gi-double-skew}
realizes all four choices of membership in $\UO,\VO$.
\end{theorem}
\begin{table}[!htbp]\centering\footnotesize
\caption{Exact $(u,v)$ inside $\GG$. Brackets give the first size,
and a dash denotes impossibility. The double frame in the last row
includes both possibilities for orthogonal parity. They are
separated in \cref{prop:gi-uv-split}.}
\label{tab:gi-uv-full}
\renewcommand{\arraystretch}{1.55}\setlength{\tabcolsep}{2pt}
\begin{tabular*}{\linewidth}{@{\extracolsep{\fill}}ccccccc@{}}
\toprule
$u\backslash v$ & $\varnothing$ & $1$ & $\sqdepth$ & $\cirdepth$ & $\bothdepth$ & $3$\\\midrule
$0$ & $\wcode{0000|-}\,[3]$ & $\wcode{0000|1}\,[8]$ & $\wcode{3200|S}\,[3]$ & $\wcode{0000|O}\,[8]$ & $\wcode{4200|B}\,[3]$ & $\wcode{3000|3}\,[3]$\\
$1$ & $\wcode{0001|-}\,[6]$ & $\wcode{0031|1}\,[10]$ & $\wcode{0111|S}\,[4]$ & $\wcode{0011|O}\,[10]$ & $\wcode{0011|B}\,[4]$ & --\\
$\sqdepth$ & $\wcode{100S|-}\,[3]$ & $\wcode{002S|1}\,[8]$ & $\wcode{003S|S}\,[2]$ & $\wcode{001S|O}\,[8]$ & $\wcode{201S|B}\,[2]$ & --\\
$\cirdepth$ & $\wcode{010O|-}\,[6]$ & $\wcode{011O|1}\,[10]$ & $\wcode{011O|S}\,[4]$ & $\wcode{013O|O}\,[10]$ & $\wcode{013O|B}\,[4]$ & $\wcode{012O|3}\,[4]$\\
$\bothdepth$ & $\wcode{130B|-}\,[3]$ & $\wcode{031B|1}\,[8]$ & $\wcode{031B|S}\,[2]$ & $\wcode{032B|O}\,[8]$ & $\wcode{233B|B}\,[2]$ & $\wcode{633B|3}\,[1]$\\
\bottomrule
\end{tabular*}
\end{table}
\FloatBarrier

\begin{lemma}[Rigidity of the first skew transpose summand]
\label{lem:gi-uv-eight}
If $n\leq9$ and $A\in\VT\setminus\VS$, then $A$ is unitarily
similar to an irreducible eight-dimensional block and at most one
scalar. Here irreducible means having no nontrivial orthogonal
reducing decomposition. If also $A\in\UA$, then $A\in\US$.
\end{lemma}
\begin{proof}
\emph{Isolating the obstruction.}
By \cref{prop:skew-parent-sums,prop:diamond-V} the skew transpose
summand has even size at least eight, hence exactly eight.
Call it $B$. If it were reducible, decompose it orthogonally into
irreducible summands. The multiset of unitary equivalence classes
of these summands is unique. Indeed, an intertwiner matching both
a matrix and its adjoint between two irreducibles is either zero
or a scalar times a unitary equivalence. Its two positive products
are scalar by the spectral theorem. Thus the dimension of the
matched intertwiner space from a given irreducible into $B$ counts
its multiplicity. Since $B\sim_u B^{\mathsf T}$, transposition
permutes these classes with multiplicities. Two distinct paired
classes can be represented by $D\oplus D^{\mathsf T}$, with the
symmetric exchange witness. A fixed class has size at most seven
and therefore has a symmetric witness by \cref{prop:diamond-V}.
Taking their sum gives $B\in\VS$, a contradiction.

The eight-dimensional summand and possible line are unique as
reducing subspaces, since they are inequivalent and each occurs
once. Any commuting antiunitary preserves them. On the line its
square is $I$. On $B$ its square is a commuting unitary, hence
scalar. That scalar is real because the antiunitary commutes with
its own square. It suffices to exclude square $-I$ on $B$.

\emph{Two negative squares.}
Suppose that the antiunitaries $T,C$ satisfy
\[
 TBT^{-1}=B,\qquad CBC^{-1}=B^\dagger,\qquad T^2=C^2=-I .
\]
Here $C=VK$ comes from the skew unitary transpose coefficient
$V$. The unitary $CT^{-1}$ exchanges $B$ and $B^\dagger$, so its
square is scalar. Multiply it by a phase to obtain a Hermitian
involution $M$. Then $MT$ is a phase times $C$, hence
$(MT)^2=-I=T^2$. It follows that $M$ commutes with $T$.

Write $B=H+L$ with $H$ Hermitian and $L$ skew-Hermitian.
The operator $T$ commutes with both. The involution $M$ commutes
with $H$ and reverses $L$. In each joint eigenspace of $H,M$
choose orthonormal pairs $x,-Tx$. Thus $T=\Omega_8 K$ in this basis.
There are four pairs. The only possible nonzero blocks of $L$ join
pairs with opposite eigenvalues of $M$. Each such block $Q$ satisfies
$QJ_0=J_0Q^*$, so it represents a quaternion. The reverse block
is $-Q^\dagger$.

The graph of nonzero blocks is bipartite on four vertices. It
must be connected by irreducibility and has at most four edges.
Choose a spanning tree. Starting at a root, rotate each new
quaternionic coordinate by a unit quaternion to make its incoming
block a positive scalar times $I_2$. There is at most one edge
left. A common quaternionic rotation diagonalizes its block,
since a nonzero quaternion block is a scalar times a unitary and
the diagonalizing unitary can be chosen with determinant one.
This leaves all tree blocks scalar. The first coordinates of the four pairs now span a
proper reducing subspace of $B$. This contradiction proves the lemma.
\end{proof}

\begin{proof}[Proof of \cref{thm:gi-uv-full}]
\emph{Exclusions and lower bounds.}
On $\CSym$ every unitary conjugation witness gives membership in
$\mathcal J$ and hence in $\JO$ by
\cref{prop:expanded-intersection-identities}. The resulting real
orthogonal witness also implements conjugation. This excludes
precisely the two indicated pairs at $v=3$.
Scalars in $\GG$ are real. Both parent tests hold in size two
inside $\GG$. The single-diamond thresholds are four and eight
by \cref{tab:diamond-minima}. If $u=1$ or $\cirdepth$, the absence
of $\VT$ requires size six by \eqref{eq:UA-J-UET-intersection} and
\cref{prop:quaternion-adjoint-through-five}. The four joint
obstructions require size ten by \cref{lem:gi-uv-eight}.

\emph{Attainment through size eight.}
The first row uses \cref{tab:gi-rv-full,tab:gi-ev-full} and
\cref{eq:junction-four-exterior,eq:UA-PT-separation-three,eq:symmetric-Q-outside-PT-three}.
The four remaining entries in the first column follow from
\cref{tab:gi-ju-table} and \eqref{eq:junction-minimal-Z3}.
For the size-two and size-four cells use
\cref{tab:eu-full,tab:gi-ju-table,tab:gi-ev-full}.
The eight-dimensional witnesses are the two real-conjugation
examples in \eqref{eq:gi-ev-eight}, the twists in
\eqref{eq:gi-jv-twists} and the two matrices of
\cref{prop:diamond-V}.

\emph{A ten-dimensional block.}
Use five coordinate pairs and put
\begin{equation}
 \begin{gathered}
 \Omega=I_5\otimes J_0,\quad
 M=\diag(1,1,-1,-1,-1)\otimes I_2,\qquad
 R=\begin{pmatrix}I_2&I_2&I_2\\ I_2&J_0&\mathrm iZ\end{pmatrix},\\
 A=\diag(1,2,3,4,5)\otimes I_2+
       3\begin{pmatrix}0&R\\-R^\dagger&0\end{pmatrix}.
 \end{gathered}
 \label{eq:gi-uv-ten}
\end{equation}
The blocks give $A\Omega=\Omega A^*$ and $AM=MA^\dagger$,
so $M\Omega$ implements transposition. Any commuting unitary
preserves the five eigenspaces of the Hermitian part. The four
identity edges of $R$ force its five blocks to coincide, and
the remaining two edges require this common block to commute
with $J_0$ and $Z$. Only scalars do so. Thus each of the three
coefficients is unique up to phase. Both $\Omega$ and $M\Omega$
are skew, excluding both symmetric arms. The two edges outside
the tree impose the two independent commutations. Also $\tr A^2=110-216=-106$, so
$s=0$.

\emph{Separating the real orthogonal tests.}
On coordinate pairs $1,3$ let $L$ act by the unitary
$\frac15\left(\begin{smallmatrix}3I_2&4\mathrm i Z\\
4\mathrm i Z&3I_2\end{smallmatrix}\right)$, acting as the identity
elsewhere. Put $D=\diag(1,1,\mathrm i,\mathrm i,\mathrm i)\otimes I_2$
and $\Phi=\diag(\mathrm i,1,\ldots,1)$ of size ten. For
$A_Q=QAQ^\dagger$ the four witnesses are
\begin{equation}
\begin{array}{c|cccc}
 Q&I&\Phi&L&LD\\ \hline
 A_Q&\wmat{013O|O}&\wmat{0031|1}&\wmat{011O|1}&\wmat{0011|O}
\end{array}
\label{eq:gi-uv-four}
\end{equation}
Indeed $L\Omega L^{\mathsf T}=\Omega$ while $D$ interchanges
$\Omega,M\Omega$ by congruence. The matrix $LML^\dagger$
has real diagonal blocks and nonzero purely imaginary off-diagonal
blocks, so neither it nor $(LML^\dagger)\Omega$ can be made
real by a phase. The twist $\Phi$ leaves $M$ fixed by similarity
and changes the phase of only the first skew pair under congruence.
These observations determine $j,u,v$.

For the remaining digit take $E(A_Q)$ from the real conjugation
test in the proof of \cref{thm:gi-ev-full}, now with $I_{10}$.
In columns one and three delete the second column of $E(A_Q)$,
corresponding to the unknown entry $(1,2)$, and in the other
two retain the entire matrix. For the resulting matrices $N$
in the displayed order, ordinary elimination gives
\[
 \det(N^{\mathsf T}N)\bmod17=14,\ 12,\ 6,\ 3 .
\]
Hence in columns one and three the real solution space is exactly
$\R\Omega$, whose nonzero elements have negative scalar square.
The other two solution spaces vanish. This verifies all four
codes. Disjoint scalar extensions prove persistence.
\end{proof}

\begin{proposition}[Separating the two parts of the antiunitary overlap]
\label{prop:gi-uv-split}
For $u=\bothdepth$ the minimum sizes at each transpose depth are
\[
\begin{array}{c|cccccc}
 &v=\varnothing&1&\sqdepth&\cirdepth&\bothdepth&3\\ \hline
 e=3&3&8&2&8&2&1\\
 e<3&5&10&4&10&2&\text{impossible}
\end{array}
\]
Each finite entry persists in every larger size.
\end{proposition}
\begin{proof}
The first row is the $e=3$ row of \cref{tab:gi-ev-full}, since
$\PTO\subseteq\US\cap\UO$. In the second row $v=3$ is excluded
by \eqref{eq:symmetric-US-parity}, and scalar matrices are excluded.

\emph{Through size four.}
For $A\in(\US\cap\UO)\setminus\PTO$, normalize a real orthogonal
antiunitary coefficient as in \eqref{eq:JO-normalized-count-types}.
Its skew block is nonempty, since otherwise the coefficient is
a parity. A two-dimensional skew block of $A$ has the form
$aI_2+bJ_0+\mathrm i(cZ+dF)$ with real coefficients, by
$BJ_0=J_0B^*$. A reflection in an eigenbasis of $cZ+dF$ preserves
that part and reverses $J_0$, giving a real orthogonal transpose
witness. Through size three the remaining block is at most a scalar,
so $A\in\VO$. In size four a $2+2$ splitting gives $\VT$, since
every two-dimensional matrix belongs to $\VS$.

For a purely skew coefficient in size four,
\cref{prop:diamond-common-witness} gives unitary reducibility.
An irreducible three-dimensional summand would leave a unique
reducing line, preserved by the commuting antiunitary of square
$-I$. This is impossible on a complex line. Thus every irreducible
summand has size at most two, again giving $\VT$.

\emph{Through size nine.}
If $A\in\VT\setminus\VS$, \cref{lem:gi-uv-eight} gives an
irreducible size-eight summand and at most a scalar. Every commuting
antiunitary preserves these summands by uniqueness and their
different sizes. Since one squares to $I$, every other one does
too. On each summand their quotient is a scalar phase, which
cancels upon squaring an antiunitary. In particular a real
orthogonal coefficient would be a parity, contradicting $e<3$.

\emph{Attainment.}
Take $B=\wmat{013B|B}$ from \cref{prop:diamond-U}. This gives
the double frame at size two. For the first four columns of the
second row use the sums
\[
\begin{array}{c|cccc}
 A &\wmat{130B|-}&\wmat{031B|1}&\wmat{031B|S}&\wmat{032B|O}\\
 (B+tI_2)\oplus A &\wmat{010B|-}&\wmat{011B|1}&\wmat{011B|S}&\wmat{012B|O}
\end{array}
\]
with $t$ real and sufficiently large to separate the spectra.
All four choices of $A$ have $e=3$. The disjoint conjugation-closed
spectra force block diagonal intertwiners, so the first block
fixes $e=1$, both blocks have $u=\bothdepth$, and the second
fixes $j,v$. The extension rule of \cref{sec:witness-extension-rule}
proves persistence.
\end{proof}

\paragraph{The two three-level paths.}
Group the two arms on each side. A row or column specifies an
exact layer, obtained by subtracting the next smaller
level. The entries give minimum sizes.
\begin{equation}
\begin{array}{c|cccc}
 & \VT^{\mathrm c}&\VT\setminus(\VS\cup\VO)
 &(\VS\cup\VO)\setminus\CSym &\CSym\\ \hline
 \GG\setminus\UA &3&8&3&3\\
 \UA\setminus(\US\cup\UO)&6&10&4&\text{--}\\
 (\US\cup\UO)\setminus\PTO&3&8&2&4\\
 \PTO &3&8&2&1
\end{array}
\label{eq:gi-union-grid}
\end{equation}
For each entry take the smallest admissible size in
\cref{tab:gi-uv-full}, splitting its last row by
\cref{prop:gi-uv-split}. Thus fifteen of the sixteen grouped
positions occur inside $\GG$. Within the two parents, eight
of the nine positions occur. The missing position would require
a complex-symmetric member of $\UA$ outside $\UO$.
For example, in the middle-by-middle cell the first matrix
is already $\wmat{003S|S}$ in size two. Requiring neither
symmetric arm there instead gives $\wmat{013O|O}$ in size ten.

\paragraph{The antiunitary endpoint on the adjoint branch.}
\label{sec:gi-ju-endpoint}
For $u=\bothdepth$ and $e=3$ the minima in order $j=0,1,2,3$
are $3,2,2,1$ from \cref{tab:gi-ej-full}. For $e<3$ they become
$5,4,4,2$. Indeed $j=0$ now requires $v=\varnothing$ and
$j=1$ excludes $\VO$ by the product rules. Use
\cref{prop:gi-uv-split}, taking $\wmat{010B|-}$ and
$\wmat{011B|S}$, respectively. For $j=2$ the lower bound four
follows from \cref{prop:gi-ej-full}. The sum
$(\wmat{013B|B}+5I_2)\oplus\wmat{432B|B}$
has disjoint conjugation-closed spectra and gives
$\wmat{012B|B}$. For $j=3$ use $\wmat{013B|B}$ itself.
In the sum the first block gives nonreal spectrum and $e=1$.
The second gives $j=2$. Both have two frames on each diamond.
Together with \cref{prop:gi-rub,tab:eu-full,prop:gi-uv-split},
this determines the antiunitary endpoint against every other branch.

This completes the ten comparisons inside $\GG$. To account for
every pair of classes, we still need the transpose positions
outside $\GG$ and the intersections with $\CC$ and $\GG$.

\subsection{The transpose coordinate outside the pseudo-Hermitian class}
\label{sec:gi-ambient}
\label{sec:ambient-symmetric-pairs}
For each descendant $\mathcal X$ of $\GG$ we have
$\CC\cap\mathcal X=\GG\cap\mathcal X=\mathcal X$,
and $\CC\cap\GG=\GG$. For $\mathcal X=\VT,\VS,\VO,\CSym$,
$\GG\cap\mathcal X$ uses the corresponding $v$ selector inside
$\GG$. To obtain $\CC\cap\mathcal X$, also include the matching
columns of the second row of \cref{tab:gi-ambient}. The first row
shows which matrices are lost by imposing $\CC$.

Outside $\GG$ the first four slots are replaced by the ambient
region. The transpose slot still distinguishes all six possibilities.
The Jordan mismatch delays the two regions in $\VT\setminus\VS$
by two dimensions. We first isolate the rank obstruction responsible
for this delay.

\begin{lemma}[A rank-four reduction for skew transpose witnesses]
\label{lem:gi-ambient-rank}
Suppose $AV=VA^{\mathsf T}$ with $V$ skew-symmetric and unitary.
If $\rank(A-\mu I)=4$ for some $\mu\in\C$, then $A\in\VS$.
\end{lemma}
\begin{proof}
Write $T=A-\mu I$, $\Theta=VK$ and $C=T\Theta$, where $K$ is
entrywise conjugation. Thus $\Theta^2=-I$ and
$\Theta T\Theta^{-1}=T^\dagger$. The coefficient $B=TV$ of $C$ is
skew-symmetric. Consequently $-C^2=BB^\dagger$ and
$\ker C=W^\perp$ for $W=\operatorname{ran}T=\operatorname{ran}C$.
In particular $C$ maps the four-dimensional space $W$ onto itself.

Split $W$ orthogonally into two $C$-invariant planes. Indeed, choose
a unit eigenvector $x$ of $-C^2$ with eigenvalue $\sigma^2>0$.
The vector $Cx/\sigma$ is unit and orthogonal to $x$ by skewness.
These two vectors span an invariant plane since $C^2x=-\sigma^2 x$.
Its orthogonal complement in $W$ is invariant by the same skewness.

In bases of these planes the compression of $\Theta$ to $W$ has
skew-symmetric coefficient
\[
 \begin{pmatrix}aJ_0&D\\-D^{\mathsf T}&bJ_0\end{pmatrix}.
\]
A change of orthonormal bases by $U_1,U_2$ replaces $D$ by
$U_1^\dagger D U_2^*$. Use a singular value decomposition to
make $D$ diagonal. The coefficient of $C$ remains block diagonal
with skew blocks. Write $x_1,x_2$ and $y_1,y_2$ for the new bases.
The two subspaces
\[
 P_+=\operatorname{span}\{x_1,y_2\},\qquad
 P_-=\operatorname{span}\{x_2,y_1\}
\]
satisfy $P_\pm\perp\Theta P_\pm$ and $CP_\pm\subseteq P_\mp$.

Now put $H_\pm=P_\pm+\Theta P_\mp$. They are mutually orthogonal
and $\Theta$ exchanges them. Orthogonal projection onto $W$ takes
$H_\pm$ into $P_\pm$, so $C H_\pm\subseteq P_\mp$.
Hence $T=C\Theta^{-1}$ preserves both $H_\pm$ and vanishes on the
orthogonal complement of their sum, which is $\Theta$-invariant.
On $H_+\oplus H_-$ use $\Theta$ on $H_+$ and $-\Theta$ on $H_-$.
This antiunitary now squares to $I$ and still takes $T$ to $T^\dagger$,
since both summands reduce $T$. On the remaining scalar summand
use ordinary conjugation in an orthonormal basis. Together these
maps give a symmetric unitary transpose witness for $A$.
\end{proof}

\begin{proposition}[Sharp exterior transpose positions]
\label{prop:gi-ambient}
The minimum sizes of the exact exterior positions are given in
\cref{tab:gi-ambient}. Every position persists in all larger sizes.
\end{proposition}
\begin{table}[!htbp]\centering\small
\caption{First sizes of all twelve exterior positions.
The last column selects complex symmetry.}
\label{tab:gi-ambient}
\renewcommand{\arraystretch}{1.34}
\begin{tabular*}{.84\linewidth}{@{\extracolsep{\fill}}lcccccc@{}}
\toprule
Ambient region & $\varnothing$ & $1$ & $\sqdepth$ & $\cirdepth$ & $\bothdepth$ & $3$\\\midrule
$M_n(\C)\setminus\CC$ & 3 & 8 & 2 & 8 & 2 & 1\\
$\CC\setminus\GG$ & 4 & 10 & 4 & 10 & 4 & 4\\
\bottomrule
\end{tabular*}
\end{table}
\FloatBarrier
\begin{proof}
\emph{Lower bounds.}
The first row has the lower bounds of \cref{prop:diamond-V},
and every two-dimensional matrix belongs to $\VT$. A Jordan mismatch needs at least four dimensions.
Suppose $A\in(\CC\setminus\GG)\cap(\VT\setminus\VS)$ and $n\leq9$.
By \cref{prop:skew-parent-sums} the skew summand must have size
at least eight, since $\VT=\VS$ through seven. Its size is even,
so it has size eight. Denote it by $B$ and its skew coefficient
by $V$. For every $\lambda$ and $k\geq1$,
$(B-\lambda I)^kV$ is skew-symmetric, hence of even rank.
The nullities of the powers are even. Their first differences
count blocks of length at least $k$, so each exact Jordan block
size occurs an even number of times at each eigenvalue of $B$.

The possible ninth scalar must be real, since otherwise its
multiplicity and its conjugate's would have opposite parity.
A mismatched nonreal pair in $B$ therefore has equal multiplicities
of at least four on each side. Multiplicity two permits only two
singletons. Thus each multiplicity is four, with partitions $(2,2)$
and $(1,1,1,1)$ in some order. At the semisimple member $\mu$,
$\rank(B-\mu I)=4$. By \cref{lem:gi-ambient-rank} the skew
summand belongs to $\VS$, a contradiction even after adding the
possible scalar.

\emph{Outside $\CC$.}
Take a minimum witness for each transpose column from
\cref{tab:diamond-minima}, using $\wmat{130B|-}$ for the exterior
of $\VT$. All lie in $\GG$. Add $\mathrm i I$ to each.
The trace now has nonzero imaginary part and every transpose
test is unchanged.

\emph{Four-dimensional mismatches.}
The double frame and $v=3$ are given by \cref{ex:mismatch} and
\eqref{eq:symmetric-Jordan-mismatch}, respectively. For the square
alone use
\[
 (\mathrm i I_2+F+\mathrm i(\sqrt2 Z-J_0))\oplus(-\mathrm i I_2).
\]
The traceless part of the first block is nonzero with square zero.
Each block lies in $\VS$. Disjoint spectra force a transpose
coefficient to split. On the first block a real orthogonal
coefficient must commute with $F$, leaving only $\pm I,\pm F$.
The skew part of $Y=I_2+\sqrt2 Z-J_0$ excludes $\pm I$, and
$YF\ne FY^{\mathsf T}$ excludes $\pm F$.
For the exterior of $\VT$ take
\[
 A=\diag(\mathrm i,\mathrm i,-\mathrm i,-\mathrm i)+E_{12}+E_{23}.
\]
Its diagonal blocks at the two distinct roots give the same
mismatch as in \cref{ex:mismatch}. For $w=x^2y^2xy$ one obtains
$\tr(w-w^{\mathrm{rev}})(A,A^\dagger)=-4$, violating
\eqref{eq:VT-trace}.

\emph{The two size-ten mismatches.}
Let $B$ be $\wmat{432B|O}$ or $\wmat{431B|1}$ of
\cref{cor:diamond-V-positive}. Both are diagonalizable with
\[
 \chi_B(t)=(t^4-11t^2+4)^2
\]
by expansion of \eqref{eq:diamond-V-positive}. Their four distinct
real eigenvalues each occur twice. Choose one, say $\lambda$, and
use a polynomial $p$ taking $\lambda$ to $\mathrm i$ and fixing
the other three roots. The new values are distinct, so another
polynomial recovers $B$ from $p(B)$. Every transpose coefficient
for $B$ works for $p(B)$ and conversely, by polynomial evaluation.
Now form
\[
 p(B)\oplus J_2(-\mathrm i).
\]
At $\mathrm i$ there are two singletons and at $-\mathrm i$ one
size-two block. Thus the characteristic polynomial is real and
the Jordan data mismatch. The new block has the exchange
coefficient in both transpose arms. Disjoint spectra force the
transpose equation to split, so the two choices give exactly
$v=\cirdepth,1$, respectively.

Finally adjoining distinct real scalars outside the spectrum
preserves the transpose tests, the ambient region and any mismatch.
This proves every entry.
\end{proof}

\subsection{Accounting for all 210 pairs of classes}
\label{sec:pair-coverage-index}
Combining the ten coordinate comparisons with the within-branch
relations and \cref{tab:gi-ambient} accounts for all
$\binom{21}{2}=210$ unordered pairs.
To count each unordered pair once, first remove $\CC,\GG$.
Assign each shared endpoint to one group only. The main sequence
keeps $\HH,\RSym$ and the real-conjugation group keeps $\PTO$.
The five disjoint groups of actual classes are then
\[
\begin{array}{c|l|r}
 &\text{Classes}&\text{Size}\\\hline
 s&\RR,\Nzero,\QQ,\QD,\HH,\RSym&6\\
 e&\EE,\PP,\PTO&3\\
 j&\mathcal J,\JO,\JS&3\\
 u&\UA,\US,\UO&3\\
 v&\VT,\VS,\VO,\CSym&4
\end{array}
\]
Counting a union as an additional node would change the question.
For instance, the $u,v$ comparison has $3\cdot4=12$ pairs of
classes. The exact $(u,v)$ table instead has $5\cdot6=30$ cells,
of which $28$ eventually occur. It records failures of membership
as well as successes.

\begin{table}[!htbp]\centering\small
\caption{The ten comparisons inside $\GG$ in the order of
\eqref{eq:gi-five-branches}. The first numeric column counts the
unordered class pairs assigned to each comparison.
The remaining columns count attainable exact pairs of coordinate
values at each size. All ten have a single position at $n=1$.
The last row of \cref{tab:gi-uv-full} is further split by
\cref{prop:gi-uv-split} when the bottom class $\PTO$ is requested.}
\label{tab:gi-coverage}
\renewcommand{\arraystretch}{1.16}
\begin{tabular*}{\linewidth}{@{\extracolsep{\fill}}ccrrrrrrl@{}}
\toprule
 & Class &\multicolumn{6}{c}{Exact pairs at size $n$}&\\
\cmidrule(lr){3-8}
Slots & pairs & $2$ & $3$ & $4$--$5$ & $6$--$7$ & $8$--$9$ & $\geq10$ & Proof and witnesses\\\midrule
$s,e$ & 18 & 16 & 19 & 19 & 22 & 24 & 24 & \cref{tab:gi-re-full}\\
$s,j$ & 18 & 17 & 22 & 22 & 22 & 22 & 22 & \cref{tab:gi-rj-full}\\
$s,u$ & 18 & 12 & 18 & 20 & 20 & 28 & 28 & \cref{tab:gi-ru-full}\\
$s,v$ & 24 & 16 & 22 & 22 & 22 & 32 & 32 & \cref{tab:gi-rv-full}\\\midrule
$e,j$ & 9  & 9  & 13 & 16 & 16 & 16 & 16 & \cref{tab:gi-ej-full}\\
$e,u$ & 9  & 5  & 8  & 14 & 14 & 14 & 14 & \cref{tab:eu-full}\\
$e,v$ & 12 & 9  & 14 & 15 & 15 & 23 & 23 & \cref{tab:gi-ev-full}\\\midrule
$j,u$ & 9  & 5  & 8  & 18 & 20 & 20 & 20 & \cref{tab:gi-ju-table}\\
$j,v$ & 12 & 6  & 10 & 15 & 15 & 23 & 23 & \cref{tab:gi-jv-table}\\\midrule
$u,v$ & 12 & 5  & 11 & 16 & 18 & 24 & 28 & \cref{tab:gi-uv-full}\\
\bottomrule
\end{tabular*}
\end{table}
\FloatBarrier
Each column of exact counts follows by retaining entries whose
minimum does not exceed $n$. These counts refer to different
projections, so adding them would count the same matrix repeatedly.
Each class pair belongs to exactly one group. This gives $141$
cross-group pairs. Within groups there are
$\binom62+3\binom32+\binom42=30$ by
\cref{sec:shared-endpoint-pairs,sec:diamond-intersections}.
The ambient classes contribute $2\cdot19+1=39$ further pairs
by \cref{sec:ambient-symmetric-pairs}. Hence
\[
 141+30+39=210=\binom{21}{2}.
\]
Different pairs may still have the same intersection.

\paragraph{Comparing dimensions two and three.}
The same pair tables give the equalities and strict inclusions
in \cref{tab:gi-low-dimensions}. For each inclusive code take
the union of the exact cells it selects at the indicated size.
A cell selected on just one side supplies a separating witness.
At size one the four transpose classes are $M_1(\C)$ and
the other seventeen classes are $\R$.

\begin{table}[!htbp]\centering\small
\caption{Selected reductions for the ten branch pairs inside $\GG$.
The rows follow \eqref{eq:gi-five-branches}. Plain codes select
inclusive intersections. At both sizes $\UA=\US$ and $\VT=\VS$.}
\label{tab:gi-low-dimensions}\label{sec:all-class-low-dimensional-atlas}
\renewcommand{\arraystretch}{1.15}
\begin{tabularx}{\linewidth}{@{}l*{2}{>{\raggedright\arraybackslash}X}@{}}
\toprule Comparison & $n=2$ & $n=3$\\\midrule
Ambient & $\CC=\GG=\mathcal J=\UA=\US$ & $\CC=\GG$, with $\mathcal J\subsetneq\US=\UA\subsetneq\GG$\\
$(s,e)$ & $\loc{3100|.}=\loc{3200|.}=\QQ$, $\loc{1100|.}=\loc{1200|.}$, $\loc{5100|.}=\loc{5300|.}=\HH$ & $\loc{3100|.}=\loc{3200|.}$, $\loc{1100|.}=\loc{1200|.}$, $\loc{5100|.}=\loc{5300|.}\subsetneq\HH$\\
$(s,j)$ & $\loc{3010|.}=\QQ$, $\loc{1010|.}=\RR$ & All four $\loc{3010|.},\loc{1010|.},\loc{3020|.},\loc{1020|.}$ remain distinct\\
$(s,u)$ & $\loc{1001|.}=\loc{100S|.}=\RR$, $\loc{3001|.}=\loc{300S|.}=\QQ$ & $\loc{1001|.}=\loc{100S|.}\subsetneq\RR$, $\loc{3001|.}=\loc{300S|.}\subsetneq\QQ$\\
$(s,v)$ & $\loc{1000|S}=\RR$, $\loc{3000|S}=\QQ$, $\HH\subseteq\VO$ & $\loc{1000|S}\subsetneq\RR$, $\loc{3000|S}\subsetneq\QQ$, $\HH\nsubseteq\VO$\\
$(e,j)$ & $\loc{0110|.}=\EE$, $\loc{0210|.}=\PP$, $\loc{0310|.}=\PTO$ & The six intersections of $\EE,\PP,\PTO$ with $\mathcal J,\JO$ are distinct\\
$(e,u)$ & $\loc{0101|.}=\loc{010S|.}=\EE$, $\loc{0201|.}=\loc{020S|.}=\PP$ & $\loc{0101|.}=\loc{010S|.}\subsetneq\EE$, $\loc{0201|.}=\loc{020S|.}\subsetneq\PP$\\
$(e,v)$ & $\loc{0300|3}=\loc{0100|3}=\loc{0000|3}$ & $\loc{0300|3}=\loc{0100|3}\subsetneq\loc{0000|3}$\\
$(j,u)$ & $\loc{0011|.}=\loc{001S|.}=\mathcal J$, $\loc{0021|.}=\loc{002S|.}=\JO$ & $\loc{0011|.}=\loc{001S|.}=\mathcal J$, $\loc{0021|.}=\loc{002S|.}=\JO$\\
$(j,v)$ & $\loc{0010|S}=\GG$, $\loc{0010|3}=\loc{0000|3}$ & $\loc{0010|S}=\mathcal J\subsetneq\loc{0000|S}$, $\loc{3000|3}\nsubseteq\loc{0010|3}$\\
$(u,v)$ & $\loc{0001|1}=\loc{000S|S}=\GG$ & $\loc{0001|1}=\loc{000S|S}=\mathcal J\subsetneq\UA$\\
Endpoints & $\HH\subseteq\PTO$, $\HH\cap\CSym=\RSym$ & $\loc{5300|.}\subsetneq\HH$, $\HH\cap\CSym=\RSym$\\\bottomrule
\end{tabularx}
\end{table}
\FloatBarrier
For the size-two Pauli tests see
\cref{sec:two-parity-local,sec:two-adjoint-local}. The cubic
spectral test and the adjoint reductions at three are in
\cref{sec:three-adjoint-local}. The proof references for all
ten rows appear in \cref{tab:gi-coverage}. For transpose
positions outside $\GG$ see \cref{tab:gi-ambient}.

\paragraph{Counting the layers along the union paths.}
\label{sec:gi-grouped}
When only the paths in \eqref{eq:gi-five-branches} are needed,
there are four layers on each diamond, including its exterior.
The $v$ layers merge the three framed values into one.
For $u$ we must first separate $e=3$ from the double frame,
because orthogonal parity is the bottom class. The layers are
then the exterior, the parent outside the union, the union
outside the bottom, and the bottom. This operation leaves the
$s,e,j$ values unchanged. It defines a coarser question about
the same matrices, without changing their codes.

\begin{table}[!htbp]\centering\small
\caption{Attainable pairs of layers in $\GG$ after grouping the arms
of each indicated diamond. At size one there is one pair in every row.
Compare the separate arm counts in \cref{tab:gi-coverage}.}
\label{tab:gi-grouped}
\renewcommand{\arraystretch}{1.14}
\begin{tabular*}{.9\linewidth}{@{\extracolsep{\fill}}crrrrrr@{}}
\toprule
Paths & $2$ & $3$ & $4$--$5$ & $6$--$7$ & $8$--$9$ & $\geq10$\\\midrule
$s,u$ & 12 & 18 & 19 & 19 & 23 & 23\\
$s,v$ & 11 & 16 & 16 & 16 & 21 & 21\\\midrule
$e,u$ & 4 & 7 & 10 & 10 & 10 & 10\\
$e,v$ & 5 & 10 & 11 & 11 & 15 & 15\\\midrule
$j,u$ & 5 & 8 & 15 & 16 & 16 & 16\\
$j,v$ & 4 & 7 & 11 & 11 & 15 & 15\\\midrule
$u,v$ & 3 & 8 & 10 & 11 & 14 & 15\\
\bottomrule
\end{tabular*}
\end{table}
\FloatBarrier
To derive each entry, take the minimum over the refined cells
of a layer and count it once that minimum is reached.
For $(s,u)$ the split is given by \cref{prop:gi-rub}.
For $(e,u)$ the bottom is already its own row in \cref{tab:eu-full}.
For $(j,u)$ use the endpoint minima in \cref{sec:gi-ju-endpoint}.
For $(s,v),(e,v),(j,v)$ merge the three framed transpose columns.
The $(u,v)$ row counts \eqref{eq:gi-union-grid} directly. For instance,
at size eight only the cell outside both middle unions but
inside both parents still awaits a witness among the fifteen
eventually attainable cells. Its first size is ten.

\FloatBarrier
\subsection{Junction patterns and the sets they determine}
\label{sec:joint-junction-proofs}
The preceding tables give the possible positions on two branches
at a time. At a four-test junction the same matrix must realize
the prescribed memberships and exclusions together. We now prove the sharp minima in
\cref{tab:junction-four-witnesses,tab:H-neighbour-patterns},
then use the realized patterns to decide when different selections
of neighbours define the same set.

% Number just the three parts of the junction argument.
\setcounter{secnumdepth}{3}
\subsubsection{Proof of the classification at the pseudo-Hermitian junction}
\label{sec:four-chain-classification}
For \cref{thm:junction-sixteen} the order of the indicators is
$\RR,\EE,\mathcal J,\UA$ inside $\GG$. The exterior and common
rows follow from \cref{prop:hierarchy-union-gap} and
\eqref{eq:junction-common-diagonal}. The lower bounds for the
pair-only and triple-only rows are in
\cref{lem:junction-pair-triple-lower-bounds}. We assemble their
witnesses from the six comparisons among $s,e,j,u$ before
treating the four singleton rows.

\begin{proposition}[Sharp dimensions for every pair-only and triple-only sector]
\label{prop:junction-four-signed-witnesses}
Each of the ten pair-only and triple-only rows of
\cref{tab:junction-four-witnesses} is nonempty exactly when $n$ is
at least its listed minimum size. All six pair-only and
all four triple-only sectors therefore occur simultaneously for every
$n\geq4$. Exactly three of these ten sectors occur at $n=2$,
seven at $n=3$, and none at $n=1$.
\end{proposition}

\begin{proof}[Proof of \cref{prop:junction-four-signed-witnesses}]
\emph{Attainment of the lower bounds.}
\Cref{lem:junction-pairs-size-two,lem:junction-pairs-size-three,lem:junction-pairs-size-four}
provide three witnesses of size two, four of size three, and three of
size four. They certify all ten rows of \cref{tab:junction-four-witnesses}
and attain every bound in \cref{lem:junction-pair-triple-lower-bounds}.
Hence all ten minimum sizes are sharp.

\emph{Extension.} Disjoint real scalar extensions preserve membership
and exclusion by the block Sylvester equations. Thus each row occurs
at every size at least its minimum, giving exactly three rows at
$n=2$, seven at $n=3$, and all ten for $n\geq4$.
\end{proof}

We establish the singleton lower bounds before constructing their witnesses.

\begin{lemma}[Lower bounds for the singleton-only sectors]
\label{lem:junction-singleton-lower-bounds}
The sectors $\pcode{1000|.}$, $\pcode{0100|.}$, and $\pcode{0001|.}$
require dimension at least three; $\pcode{0010|.}$ requires dimension
at least four.
\end{lemma}
\begin{proof}
At $n\leq2$,
$\mathcal J=\UA=\GG$, excluding all singleton-only sectors inside
$\GG$. This proves the lower bound three for $\pcode{1000|.},\pcode{0100|.},\pcode{0001|.}$.
The stronger inclusion $\mathcal J\subseteq\UA$ through $n=3$
excludes $\pcode{0010|.}$ there, giving its lower bound four.
\end{proof}

\begin{lemma}[Certificates for the four singleton-only sectors]
\label{lem:junction-singleton-certificates}
The sectors $\pcode{1000|.}$, $\pcode{0100|.}$, and $\pcode{0001|.}$
have witnesses $\wmat{3000|S}$, $\wmat{0200|-}$, and
$\wmat{000S|-}$ of size three. The sector $\pcode{0010|.}$ has
the size-four witness $\wmat{0030|-}$.
\end{lemma}
\begin{proof}
We work in the bit order $\RR,\EE,\mathcal J,\UA$ and supply
exact witnesses for the four singleton rows. We use two elementary
necessary conditions. First,
\begin{equation}
 A\in\mathcal J\cup\UA\quad\Longrightarrow\quad
 f(A):=\tr(A^2A^\dagger)\in\R.
 \label{eq:singleton-mixed-trace-test}
\end{equation}
Indeed unitary similarity to the adjoint carries this trace to
$\tr((A^\dagger)^2A)=f(A)^*$ by cyclicity; unitary similarity to
$A^*$ also conjugates the trace, with the adjoint letter matched.
Second, for $A=H+\mathrm iG$ with $H,G$ Hermitian, a unitary adjoint
intertwiner $V$ satisfies $HV=VH$, $GV=-VG$, whereas a unitary
coefficient $S$ of a commuting antiunitary satisfies $HS=SH^*$, $GS=-SG^*$.
These follow by also taking adjoints of the original intertwining
equations and using unitarity. When $H$ is real simple diagonal,
both $V$ and $S$ must be diagonal unitary matrices.

\emph{Real-spectrum only: $\pcode{1000|.}$.} Set
\begin{equation}
 \wmat{3000|S}=\begin{pmatrix}1&\mathrm i&\mathrm i\\0&2&\mathrm i\\0&0&3\end{pmatrix}.
 \label{eq:junction-singleton-R}
\end{equation}
Its distinct eigenvalues $1,2,3$ put it in $\QQ\subseteq\RR$.
Exact multiplication gives $f(\wmat{3000|S})=48+\mathrm i$, excluding both
$\mathcal J$ and $\UA$. Its entrywise real part is
$X=\diag(1,2,3)$, so a real intertwiner commuting with $X$ must be
$S=\diag(s_1,s_2,s_3)$. Anticommutation with the imaginary part gives
$s_1+s_2=s_1+s_3=s_2+s_3=0$ from its three upper off-diagonal
entries. Thus $S=0$, excluding $\EE$. This proves the $\pcode{1000|.}$ row.

\emph{Real-conjugation only: $\pcode{0100|.}$.} Set
\begin{equation}
 \wmat{0200|-}=\begin{pmatrix}1+\mathrm i&1&1+\mathrm i\\
 \mathrm i&2-\mathrm i&\mathrm i\\0&0&3\end{pmatrix},\qquad
 \mathcal P=\begin{pmatrix}1&-2&0\\0&-1&0\\0&0&1\end{pmatrix}.
 \label{eq:junction-singleton-E}
\end{equation}
We have $\mathcal P^2=I$ and $\wmat{0200|-}\mathcal P=\mathcal P(\wmat{0200|-})^*$, so
$\wmat{0200|-}\in\PP\subseteq\EE$. Its characteristic polynomial is
$(t-3)(t^2-3t+3)$, whose nonreal pair
$(3\pm\sqrt3\mathrm i)/2$ excludes $\RR$.
Also $f(\wmat{0200|-})=60+3\mathrm i$, excluding both $\mathcal J$ and
$\UA$. This proves the $\pcode{0100|.}$ row. To verify the transpose
slot used in \cref{tab:gi-ev-full}, put $A=\wmat{0200|-}$.
Direct multiplication gives
\[
 \tr\bigl((AA^\dagger-A^\dagger A)^3\bigr)=135.
\]
Transposition reverses the sign of this trace, while unitary
similarity preserves it. Thus $A\notin\VT$ and $v=\varnothing$.

\emph{Unitary-adjoint only: $\pcode{0010|.}$.}
Take the four-dimensional matrix $A=\wmat{0030|-}$ of
\eqref{eq:junction-singleton-J}. Its
\hyperref[ex:aux-adjoint]{verification} gives a symmetric
orthogonal adjoint witness, the obstruction $\tr(A^2)=-2$ to
real spectrum, and the exclusions of $\EE$ and $\UA$.
Thus the only one of the four upper classes present is
$\mathcal J$. This proves the $\pcode{0010|.}$ row.

\emph{Antiunitary only: $\pcode{0001|.}$.} Set
\begin{equation}
 \begin{gathered}
 \wmat{000S|-}=\frac15\begin{pmatrix}
 5&-5\mathrm i&3-4\mathrm i\\
 -5\mathrm i&10&4+3\mathrm i\\
 -3-4\mathrm i&-4+3\mathrm i&15
 \end{pmatrix},\\
 U=\diag\!\left(1,\mathrm i,\frac{3+4\mathrm i}{5}\right),\qquad
 \wmat{030B|-}=\begin{pmatrix}1&1&1\\-1&2&1\\-1&-1&3\end{pmatrix}.
 \end{gathered}
 \label{eq:junction-singleton-U}
\end{equation}
The real $\wmat{030B|-}$ is the matrix already used in
\cref{prop:hierarchy-union-gap}. Direct multiplication gives
$\wmat{000S|-}=U\wmat{030B|-}U^\dagger$ with unitary $U$. Thus $UKU^\dagger$ is a
commuting antiunitary involution, proving $\wmat{000S|-}\in\US\subseteq\UA$.
Its characteristic polynomial $(t-2)((t-2)^2+2)$ has a nonreal pair,
so $\wmat{000S|-}\notin\RR$. Its Hermitian part is $\diag(1,2,3)$, and every
off-diagonal coupling of its Hermitian $G=(\wmat{000S|-}-(\wmat{000S|-})^\dagger)/(2\mathrm i)$
is nonzero. A unitary adjoint intertwiner would therefore be diagonal
with $s_1=-s_2$, $s_1=-s_3$, $s_2=-s_3$, an impossibility.
This excludes $\mathcal J$. Finally, for the entrywise imaginary part,
\begin{equation}
 Y=\begin{pmatrix}0&-1&-4/5\\-1&0&3/5\\-4/5&3/5&0\end{pmatrix},\qquad
 \tr(Y^3)=\frac{72}{25}\ne0.
 \label{eq:junction-singleton-U-certificate}
\end{equation}
A real invertible conjugation witness would make $Y$ similar to
$-Y$, forcing $\tr(Y^3)=0$. Hence $\wmat{000S|-}\notin\EE$, proving $\pcode{0001|.}$.

\end{proof}

\begin{proof}[Completion of the proof of \cref{thm:junction-sixteen}]
\emph{Attainment of the lower bounds.}
The four matrices in \cref{lem:junction-singleton-certificates}
attain the bounds proved in \cref{lem:junction-singleton-lower-bounds}.

\emph{Extension.}
Adjoining distinct disjoint real scalar blocks
preserves each positive membership and each exclusion by the
block-intertwiner argument of \cref{sec:witness-extension-rule}.

\emph{Completeness and counts.}
The six pair-only and four triple-only rows are already sharp by
\cref{prop:junction-four-signed-witnesses}. The common $\pcode{1111|.}$ row has
minimum one via $D_n$, and the exterior $\pcode{0000|.}$ row has minimum three
by \cref{prop:hierarchy-union-gap}. Thus all sixteen patterns have
sharp minima. Their minimum-size distribution is one at size one,
three at size two, eight at size three, and four at size four.
Counting all rows whose minimum is at most $n$ gives
\eqref{eq:junction-sixteen-counts}, with no other pattern left to classify.
\end{proof}

\subsubsection{Proof of the Hermitian-junction classification}
\label{sec:H-neighbour-patterns}
For \cref{thm:H-neighbour-patterns} we switch to
$\QD,\JS,\US,\VS$ in the order of \cref{tab:H-neighbour-patterns}.
The lower bounds use the unitary orbit identity
\eqref{eq:UA-J-UET-intersection} and the real-spectrum threshold
in \cref{prop:real-spectrum-unitary-square-gap}. One of the
size-eight constructions also uses the commutant reduction in
\cref{lem:quaternionic-positive-commutant}.

\begin{proof}[Proof of \cref{thm:H-neighbour-patterns}]
\emph{Lower bounds.}
At one the first three conditions mean reality and every scalar
satisfies the last. At two the transpose test is automatic and
$\US=\GG$, so either $\QD$ or $\JS$ implies $\US$.
Inside $\GG$ this also excludes the second row through size two.
Through three, $\JS\subseteq\US\cap\VS$ by
\cref{thm:hierarchy-complete}. Finally, through seven,
\begin{equation}
 \JS\cap\US\subseteq\VS,\qquad
 \QD\cap\JS\cap\VS\subseteq\US .
 \label{eq:H-neighbour-implications}
\end{equation}
Indeed the first pair implies $\VT$ by
\eqref{eq:UA-J-UET-intersection}, and $\VT=\VS$ in these sizes.
The adjoint and transpose conditions in the second imply $\UA$.
Now $\QD\subseteq\RR$ and
$\RR\cap\UA=\RR\cap\US$ through seven. This excludes exactly
the three rows whose minimum is eight among the rows still
available from size four. Together these arguments give every
lower bound in \cref{tab:H-neighbour-patterns}.

\emph{Existing representatives.}
In the first row the commutator cube trace in
\cref{prop:hierarchy-union-gap} excludes $\VT$.
The exterior scalar $[\mathrm i]$ in the second row extends by
distinct real scalars and stays outside $\CC$. For the other
entries with earlier certificates, read the full codes using
$s\geq4$, $j=3$, a square on $u$, and a square on $v$ or $v=3$.
In particular $J_0$ is real with nonreal spectrum, and $F$
implements its adjoint and transpose. The common cell contains
$[1]$ and, from size two, $\wmat{433B|B}$ outside $\HH$.
Six constructions remain.

\emph{Two size-three witnesses.}
Let $R$ reverse three coordinates. Take
\begin{equation}
 A=\wmat{4200|B}=\mathrm i
 \begin{pmatrix}0&2&4\\-1&0&2\\-1&-1&0\end{pmatrix},
 \qquad
 B=\wmat{430B|-}=\begin{pmatrix}0&2&0\\1&0&1\\0&1&0\end{pmatrix}.
 \label{eq:H-neighbour-three}
\end{equation}
The diagonal metrics are $\diag(1,2,4)$ and $\diag(1,2,2)$.
For $A$, the matrix $\diag(2,1,1/2)R$ is a real parity, and $R$
itself implements transposition. But $\tr(A^2A^\dagger)=3\mathrm i$
excludes $\UA$ and $\mathcal J$ by the mixed-trace condition in
\cref{prop:hierarchy-union-gap}. For $B$, reality gives parity $I$.
Here $\tr((BB^\dagger-B^\dagger B)^3)=9$, excluding $\VT$
and therefore also $\mathcal J$ since $B$ is real.

\emph{A diagonal similarity at size four.}
In this step and the next write
\[
 H_0=\begin{pmatrix}B&C\\ C^\dagger&B\end{pmatrix},\qquad
 A=L^{-1}H_0L,\quad B=B^\dagger,\quad L>0\ \text{diagonal}.
\]
The matrix $L^2$ is a metric. If a symmetric orthogonal involution
$M$ commutes with $H_0$ and $MLM=cL^{-1}$ for $c>0$, then
$MAM=A^\dagger$ by substitution. First take
\begin{equation}
 \begin{gathered}
 B=F,\quad C=F+\mathrm iJ_0,\quad L=\diag(1,2,8,4),\\
 M=F\otimes I_2,\qquad A=\wmat{4230|-}.
 \end{gathered}
 \label{eq:H-neighbour-four}
\end{equation}
Here $c=8$, and $L^{-1}(I_2\otimes F)L$ is a real parity since
$FC^*F=C$. To exclude $\UA$, order the coordinates as $(1,3;2,4)$.
Then $A^2$ is real and block diagonal, with blocks
\[
 D_r^{-1}(3I_2+2F)D_r,\qquad D_r=\diag(1,r),\qquad r=8,2 .
\]
Indeed the upper off-diagonal block of the reordered $H_0$ is
$I_2+(1+\mathrm i)F$ and its product with its adjoint is $3I_2+2F$.
Both blocks of $A^2$ are nonnormal, hence unitarily irreducible
in size two. Their squared Frobenius norms $18+4(r^2+r^{-2})$
differ. A unitary conjugation coefficient for $A$ must commute
with $A^2$ and its adjoint. Its off-diagonal blocks must vanish.
Indeed, for a matched intertwiner $X$ between the two blocks,
$X^\dagger X$ commutes with one block and its adjoint, so is
scalar by irreducibility. A nonzero $X$ would therefore give a
unitary equivalence, contradicting the different norms. The
diagonal blocks of the coefficient are scalar by the same
irreducibility. Cancelling the real diagonal scalings in the
upper off-diagonal equation would now make $I_2+(1+\mathrm i)F$
proportional to its conjugate, which is impossible.
Since $A\in\JS$, this also excludes $\VT$ by
\eqref{eq:UA-J-UET-intersection}.

\emph{The size-eight witness missing the symmetric antiunitary test.}
In the same construction take
\begin{equation}
 \begin{gathered}
 B=F\otimes I_2,\quad
 C=\begin{pmatrix}J_0&2I_2\\2I_2&\mathrm iF\end{pmatrix},
 \quad L=\diag(1,2,1,1/2)\otimes I_2,\\
 M=F\otimes I_2\otimes Z,\qquad
 S=I_4\otimes J_0,\qquad A=\wmat{423O|B}.
 \end{gathered}
 \label{eq:H-neighbour-eight}
\end{equation}
Here $c=1$. The identities $MH_0M=H_0$ and $H_0S=SH_0^*$
give $AM=MA^\dagger$ and $AS=SA^*$ since $LS=SL$.
The two coefficients also give $A(MS)=(MS)A^{\mathsf T}$
by the real orthogonal product rule. Indeed $MS=F\otimes I_2\otimes F$
is symmetric and orthogonal. Moreover $L^{-1}(MS)L$ is a real
parity, since $H_0(MS)=(MS)H_0^*$.

To rule out a symmetric conjugation coefficient, first observe that
$H_0$ commutes with $SK$ of square $-I$. Its eigenspaces have even
dimension, since an eigenvector and its antiunitary image form an
orthogonal pair and the orthogonal complement is invariant.
Multiplication gives
\[
 (H_0^2-6I)^2=26I,\qquad
 (\tr H_0,\tr H_0^2,\tr H_0^3,\tr H_0^4)=(0,48,0,496).
\]
Halving the four traces and using Newton's identities yields
$x^4-12x^2+10$ for the four eigenvalues counted once per pair.
They are distinct. In paired orthonormal eigenbases,
\cref{lem:quaternionic-positive-commutant} therefore applies with
$H_0,L$ in place of its $D,R$ once we check the joint commutant.

Regroup the four coordinate pairs as $(1,3;2,4)$. A matrix commuting
with $L$ has form $\diag(W_0,W_2,W_4)$ with sizes $4,2,2$.
The off-diagonal block of $H_0$ in this grouping is
$Y=\left(\begin{smallmatrix}1&2\\2&1\end{smallmatrix}\right)\otimes I_2$.
The two off-diagonal commutation equations give
$[\diag(W_2,W_4),Y^2]=0$, so $W_2=W_4=W$. Invertibility of $Y$
then gives $W_0=\diag(W,W)$. The remaining blocks force $W$ to
commute with $J_0$ and $\mathrm iF$, hence to be scalar.
The lemma now makes every commuting unitary of $A$ scalar.
Thus all unitary conjugation coefficients are phase multiples
of $S$, excluding $\US$ and orthogonal parity. Also
$A\notin\CSym$, since $\CSym\cap\PP=\CSym\cap\PTO$.
This proves all five coordinates.

\emph{The two size-eight witnesses missing the symmetric transpose test.}
Take the two real matrices $L_8=\wmat{032B|O}$ and
$G=\wmat{432B|O}$ from \cref{prop:skew-union-thresholds} and
\eqref{eq:diamond-V-positive}. With $L=I_4\otimes\diag(1,\mathrm i)$
put
\begin{equation}
 \wmat{033B|O}=LL_8L^\dagger,\qquad
 \wmat{433B|O}=LGL^\dagger .
 \label{eq:H-neighbour-phases}
\end{equation}
Both original matrices have the skew adjoint and transpose
coefficient $\Omega_8=I_4\otimes J_0$. The adjoint equation
transforms by similarity, so the phase choice
$L(\mathrm i\Omega_8)L^\dagger=I_4\otimes F$ supplies $\JS$.
The transpose equation transforms by congruence, giving
$L\Omega_8L^{\mathsf T}=\mathrm i\Omega_8$. A phase restores the
real orthogonal coefficient, and $\VS$ remains excluded by unitary
invariance. Both have parity $LL^{\mathsf T}=I_4\otimes Z$.
The first keeps nonreal spectrum and the second keeps the original
diagonal metric because it commutes with $L$.

All rows persist by disjoint real scalar extension. Counting the
attained rows proves \eqref{eq:H-neighbour-count}.
\end{proof}

In particular each of the four tests is indispensable for defining
their intersection from size eight. The witnesses omitting only
$\QD,\JS,\US,\VS$ first appear at $2,2,8,8$, respectively.
At $n\geq8$ all fifteen nonempty selections of these four tests
therefore define distinct positive intersections. For two different
selections, omit one test in their symmetric difference and satisfy
all the others. The resulting witness distinguishes the selections.

\subsubsection{Distinct unions and intersections at the eleven junctions}
\label{sec:junction-selections}
We have classified the patterns for the two four-test junctions.
We now count the sets obtained by taking a union or intersection
over any nonempty selection of neighbours at each junction.
For example, the four superclasses of $\HH$ give fifteen
nonempty selections. Two selections may define the same
intersection even when their lists of tests differ.

\begin{corollary}[Distinct sets obtained at each junction]
\label{cor:junction-selections}
Use unions for incoming arrows and intersections for outgoing
arrows. The numbers of distinct sets obtained separately at
each vertex of \cref{tab:junction-map} are as follows.
\begin{equation}
 \begin{array}{ll|rrrrr}
 &\text{Vertex}&1&2&3&4\text{--}7&\geq8\\\hline
 \cup&\GG   &1&4&11&15&15\\
     &\EE   &1&3&3&3&3\\
     &\UA   &1&2&2&3&3\\
     &\VT   &1&2&2&2&3\\
     &\US   &1&2&3&3&3\\
     &\VS   &2&3&3&3&3\\\hline
 \cap&\UO   &1&2&3&3&3\\
     &\HH   &2&5&9&12&15\\
     &\PTO  &1&4&5&7&7\\
     &\CSym &1&2&2&2&3\\
     &\RSym &2&5&6&6&6
 \end{array}
 \label{eq:junction-selection-counts}
\end{equation}
The column headings are the sizes $n$. The vertex itself is
counted only when a selection actually gives that set.
\end{corollary}
\begin{proof}
For an allowed membership pattern let $B$ be the subset of
neighbours present. A selection $T$ accepts the pattern exactly
when $B\cap T\ne\varnothing$ for a union or $T\subseteq B$ for an
intersection. Two selections give the same set exactly when they
accept the same patterns. Thus the membership tables for the
individual junctions suffice for every comparison.

\emph{Two neighbours.} The counts are one for equal sets, two
for a strict inclusion and three for incomparable sets. Apply
\cref{thm:hierarchy-complete} to each two-neighbour row.

\emph{Three neighbours.} At $\PTO$ use \cref{tab:eu-full}.
At one all three tests agree. At two $\US$ contains the other
two, which are incomparable, leaving the three singles and
$\PP\cap\UO=\PTO$. At three $\UO\subsetneq\US$ still holds,
but $\PP\cap\US$ becomes a fifth set. From four all eight
membership patterns occur. At $\RSym$ use
\cref{prop:hierarchy-real-symmetric-gap}. The triple always equals
$\HH\cap\CSym$. At two the additional inclusion $\HH\subseteq\PTO$
leaves five sets. From three the seven possible patterns distinguish
all six remaining selections. At one the only sets are $\R,\C$.

\emph{Four neighbours at $\GG$.} At one all sets coincide. At
two, $\mathcal J=\UA=\GG$ leaves the two classes $\RR,\EE$,
their union and $\GG$. At three, $\mathcal J\subsetneq\UA$
allows us to delete $\mathcal J$ when $\UA$ is selected. This
merges four pairs of selections, giving $15-4=11$. The twelve
realized patterns in \cref{tab:junction-four-witnesses} distinguish
the remaining unions. From four the four singleton-only witnesses
distinguish all fifteen.

\emph{Four neighbours at $\HH$.} At one only $\R,\C$ occur.
At two $\VS$ is universal and $\US$ contains $\QD$ and $\JS$,
so only the four singles and $\QD\cap\JS$ remain. At three the
seven nonempty selections avoiding $\JS$ are distinct. Those
containing $\JS$ reduce to $\JS$ and $\QD\cap\JS$. At sizes
four through seven, \eqref{eq:H-neighbour-implications} identifies
$\JS\cap\US$ with $\JS\cap\US\cap\VS$ and identifies
$\QD\cap\JS\cap\US$ and $\QD\cap\JS\cap\VS$ with the fourfold
intersection. These identifications remove three of the fifteen
selections. In each range the attained rows of
\cref{tab:H-neighbour-patterns} separate the remaining sets by
the acceptance rule above. From eight each test can be omitted
on its own while the other three hold.
\end{proof}

The counts in \eqref{eq:junction-selection-counts} are local.
The same set can occur at different vertices, so adding the counts
would count some sets more than once. The global count of distinct
positive intersections is given in \cref{thm:positive-586}.

\setcounter{secnumdepth}{2}
\subsection{Tests and reduction rules for higher intersections}
\label{sec:higher-overlaps}
For a given matrix, the following rules decide membership in
the intersection of any nonempty selection of the twenty-one classes.
\begin{enumerate}
\item Remove a containing class whenever its subclass is present,
using \cref{thm:hierarchy-complete} at the given size. Intersect
the surviving allowed values in each coordinate. On either
diamond the two arm tests together require both frames.
If a union is specified, distribute it over the other tests.
Retain the ambient condition explicitly for a selection involving
only $\CC$ and transpose classes.
\item A factor $\RSym$, or the simultaneous factors $\HH,\CSym$,
reduce the whole intersection to $\RSym$.
\item In the presence of $\HH$ or $\CSym$, a PT factor can be
strengthened to $\PTO$ by \cref{prop:expanded-intersection-identities}.
With $\CSym$, the two metric factors $\mathcal J,\JO$ give the same
intersection; a PT factor already implies both of them. A simultaneous
$\CSym$ and $\EE$ factor reduces to $\CSym\cap\mathcal J$ by
\eqref{eq:ER-symmetric-identity}. With $\CSym$, a $\US$ factor
reduces to $\CSym\cap\PTO$ by \cref{prop:symmetric-US-parity}; a $\UA$ factor
reduces to $\CSym\cap\mathcal J$. The same respective reductions
hold for $\JS$ and $\UO$. A simultaneous $\QD,\CSym$ requirement
reduces the entire intersection to $\RSym$.
\item Any two of $\UA,\VT,\mathcal J$ imply the third. The same
holds for $\UO,\VO,\JO$. Apply the endpoint identities in
\cref{sec:shared-endpoint-pairs} where relevant.
\item Conjoin the surviving predicates of
\cref{sec:membership-algorithms}. In particular, use
\eqref{eq:Nzero-test} for $\Nzero$, \cref{thm:QD-cycles}
for $\QD$ and \cref{tab:matched-tests} for the unitary
and orthogonal witnesses. On the transpose branch alone no
spectral reality or conjugate pairing is required.
\end{enumerate}
All these are finite real polynomial equalities, inequalities or
finite-dimensional feasibility conditions. In particular a positive
semidefinite Hermite matrix means all its principal minors are nonnegative.
The procedure covers all $2^{21}-1$ nonempty selections.
The metric, parity and unitary witnesses may be chosen separately.
Pairwise admissibility of exact slot values is weaker than this
simultaneous test. For example, $j=0,u=\bothdepth,v=\bothdepth$
has three attainable pairs by size three, but $\UA$ and $\VT$
together force $j\geq1$.

Three examples of the positive tests are
\begin{align}
 \PTO\cap\QQ\cap\JO
   &: \quad\mathsf P_{\mathrm O}\land\mathsf O\land\mathsf L\land\mathsf D,\\
 \CSym\cap\PP\cap\mathcal J\cap\QQ&=(\CSym\cap\PTO)\cap\QQ,\\
 \HH\cap\PP\cap\JO&=(\HH\cap\PTO).
\end{align}
Here $\mathsf P_{\mathrm O}$ denotes \eqref{eq:PT-orthogonal-projector}.
As a further example,
\[
 \QD\cap\UO\cap\VO=\QD\cap\UO\cap\JO
 \quad\text{and}\quad
 \QD\cap\UO\cap\VO=\QD\cap\PTO\cap\JO\quad(n\leq5),
\]
by the orthogonal product rule and \cref{prop:gi-rub}.
Counting distinct intersection sets requires identifying equal
selections. The $1,9,17$ count below applies only to the specified
five-class subfamily in \cref{sec:five-class-reductions}.
For the local PT refinements see \cref{sec:PT-sectors-Euler}.

\FloatBarrier
\section{Counting exact patterns and positive intersections}
\label{sec:refined-full-count}
We first turn the pair minima into bounds and then decide which
codes attain those bounds. The exterior positions are counted
separately using \cref{tab:gi-ambient}.
Write $N_{21}(n)$ for the number of distinct membership patterns of
the twenty-one classes in $M_n(\C)$. We write $m_{21}(w)$ for the minimum
size $m(w)$ in \cref{main:patterns}, to distinguish it from the
minimum sizes of two-coordinate projections. Different pairs may
require different witnessing matrices. To bound the number
of simultaneous patterns, first require all ten pairs to pass, then
impose the identities that involve three or more coordinates.

\begin{proposition}[Successive bounds on the full catalogue]
\label{prop:refined-full-bounds}
The last column of \cref{tab:refined-full-bounds} bounds $N_{21}(n)$
from above. The exterior column is exact. It is already included in
each of the last three columns.
\end{proposition}
\begin{table}[htbp]
\centering\small
\caption{Successive counts of full codes. Nesting is the bound of
\cref{tab:full-nesting-counts}. Exterior counts the attainable transpose positions
in the two regions outside $\GG$. Pairs uses all ten minima inside $\GG$, Identities
adds simultaneous implications, and Split overlap distinguishes the
part of the antiunitary overlap outside $\PTO$.}
\label{tab:refined-full-bounds}
\begin{tabular*}{.96\linewidth}{@{\extracolsep{\fill}}lrrrrr@{}}
\toprule
$n$ & Nesting & Exterior & Pairs & Identities & Split overlap\\\midrule
$1$ & 2 & 1 & 2 & 2 & 2\\
$2$ & 221 & 3 & 74 & 51 & 50\\
$3$ & 467 & 4 & 178 & 115 & 113\\
$4$ & 1141 & 8 & 471 & 203 & 194\\
$5$ & 1141 & 8 & 471 & 203 & 199\\
$6$--$7$ & 1141 & 8 & 628 & 253 & 253\\
$8$--$9$ & 1705 & 10 & 1279 & 501 & 471\\
$\geq10$ & 1705 & 12 & 1481 & 593 & 593\\
\bottomrule
\end{tabular*}
\end{table}
\begin{proof}
\emph{Exterior and pair minima.}
In this proof $S,O,B$ abbreviate the exact symbols
$\sqdepth,\cirdepth,\bothdepth$ in either diamond. In particular
$S$ and $O$ exclude the other arm. The unframed union selector
does not enter the enumeration. In the order
$\varnothing,1,S,O,B,3$ for $v$, the two rows of
\cref{tab:gi-ambient} have minima
\[
 (3,8,2,8,2,1),\qquad (4,10,4,10,4,4).
\]
Let $E_n$ count entries at most $n$ in these two rows together.
Inside $\GG$ let $w=(s,e,j,u\mid v)$ run through the
$7\cdot4\cdot4\cdot5\cdot6=3360$ words of
\eqref{eq:full-code-alphabets}. For slots $a,b$ write $m_{ab}$
for the minimum in the corresponding table cited in
\cref{tab:gi-coverage}, with a dash read as $\infty$. Put
\[
 m_{\mathrm{pair}}(w)=\max_{a<b}m_{ab}(w_a,w_b).
\]
A matrix realizing $w$ realizes every one of its pairs, so its size
is at least $m_{\mathrm{pair}}(w)$. This already enforces the pairwise inclusions.

\emph{Simultaneous identities.}
Let $I_n(w)$ be one when all the following conditions hold and
zero otherwise.
\begin{enumerate}
\item Neither of the two triples of predicates
\[
 (j\geq1,\ u\ne0,\ v\ne\varnothing),\qquad
 (j\geq2,\ u\in\{O,B\},\ v\in\{O,B,3\})
\]
has exactly two true entries. The unitary and real orthogonal product
rules, with the appropriate conjugations of the coefficients,
give the third test from any two by \eqref{eq:UA-J-UET-intersection}
and \cref{sec:gi-uv-full}.
\item At $s=5$ require $j=3$, $e\ne2$ and
$(e>0)\Longleftrightarrow(u=B)\Longleftrightarrow(v=B)$.
At $s=6$ only $\wcode{633B|3}$ is possible.
These are the Hermitian endpoint identities of
\cref{sec:shared-endpoint-pairs}.
\item At $v=3$ the only possibilities for $(e,j,u)$ are
$(0,0,0),(1,2,O),(3,3,B)$ by
\eqref{eq:ER-symmetric-identity}, \cref{prop:symmetric-US-parity}
and \eqref{eq:symmetric-PT-orthogonal}.
\item At $n=2$ require $e\geq2$ whenever $s\geq1$ and $j\geq2$,
by \eqref{eq:intersections-two-JO-in-P}.
\end{enumerate}

\emph{Splitting the overlap.}
For $u=B$ and $e<3$ the real orthogonal coefficient forces $e>0$.
The relevant minima for this part of the overlap can exceed
the ordinary pair minima. Read the following rows at the indicated
coordinate and let $d(w)$ be the maximum of the three applicable
entries, using the row for the actual $e$ in the first comparison.
\[
\begin{array}{cll}
 \text{Slot}&\text{Order}&\text{Minima}\\ \hline
 s\ (e=1)&0,1,2,3,4,5,6&2,6,6,6,8,8,\infty\\
 s\ (e=2)&0,1,2,3,4,5,6&4,4,4,4,6,\infty,\infty\\
 j&0,1,2,3&5,4,4,2\\
 v&\varnothing,1,S,O,B,3&5,10,4,10,2,\infty
\end{array}
\]
These are the bounds in \cref{prop:gi-rub,sec:gi-ju-endpoint,prop:gi-uv-split}.
Set $d(w)=0$ outside this case, and $d(w)=\infty$ for the
impossible combination $u=B,e=0$.
For example, at size two the word $(0,1,1,B,S)$ passes the
preceding tests but its $j$ and $v$ entries here both require size four.
With brackets denoting indicators, the last three columns are therefore
\[
 E_n+\sum_{w:\,m_{\mathrm{pair}}(w)\leq n} f(w),\qquad
 f(w)=1,\quad I_n(w),\quad I_n(w)[d(w)\leq n],
\]
respectively. The program
\texttt{anc/\allowbreak full\_intersection\_bounds.py} evaluates the sum for each row.

\emph{A direct count from size ten.}
Fix $s\in\{0,1,2,3,4\}$ and omit $v=3$ for now.
In order $u=0,1,S,O,B$, the numbers of choices for $e$ are
$3,3,3,2,3$ by \cref{tab:eu-full}. For each allowed $e$ the
two triples above leave $8,9,9,7,7$ choices of $(j,v)$.
For $u=0$ one needs $j=0$ or $v=\varnothing$, giving $5+3$.
For $u=1,S$ there is the pair $(0,\varnothing)$ and there are
$3\cdot4-2\cdot2$ nonzero pairs after the orthogonal restriction.
For $u=O,B$ there are $(0,\varnothing)$, two choices at $j=1$
and two choices at each of $j=2,3$. The remaining pair tables
impose no further restrictions in these five rows. Thus each gives
\[
 3\cdot8+6\cdot9+5\cdot7=113.
\]
At $s=5$ the choices $e=0,1,3$ give three words. Restoring $v=3$
gives three words at each $s=0,1,2,3$ and only the real-symmetric
word for $s\geq4$, since $\QD\cap\CSym=\RSym$. The interior count
is $5\cdot113+3+13=581$. The twelve exterior positions give the
preliminary bound $593$. A further restriction on the $s=4$ row
will lower this bound in \cref{cor:three-better-bounds}.
\end{proof}
\FloatBarrier

\begin{lemma}[Memberships of a separated direct sum]
\label{lem:signed-meet-rule}
Let $M(A)$ be the set of labels of classes containing $A$ as in
\cref{thm:hierarchy-complete}. If $\spec A$ is disjoint from
both $\spec B$ and $\spec(B^*)$, then
\begin{equation}
 M(A\oplus B)=M(A)\cap M(B).
 \label{eq:signed-meet-rule}
\end{equation}
\end{lemma}
\begin{proof}
Separation prevents an unmatched nonreal eigenvalue or Jordan block
in one summand from acquiring its conjugate partner in the other.
This proves the assertion for $\CC$ and $\GG$. The other spectral
and entrywise conditions hold blockwise. A positive diagonal metric
restricts to each block and conversely the block metrics combine
by direct sum. For each intertwining equation, the off-diagonal blocks
solve homogeneous Sylvester equations with disjoint spectra and hence
vanish. Invertibility, reality, involutivity, unitarity, orthogonality
and symmetry of the witness restrict to both blocks. Conversely
the direct sum of two witnesses satisfies the same requirements.
\end{proof}

A sufficiently large real shift of $B$ always gives separation.
The formula then uses $M(B+tI)$ for the shifted block.
All tests except $\Nzero$ are invariant under real shifts.
For example $J_2(0)$ belongs to $\Nzero$ and $J_2(1)$ does not.
In particular one may shift a diagonalizable block freely.
This explains the choice of summand in the constructions below.

\subsection{Exact patterns at size two}
\label{sec:full-two-classification}
At size two the two diamonds have their symmetric arms filled.
The two orthogonal tests can still separate matrices in the same
symmetric arms. We determine all five coordinates explicitly.

\begin{theorem}[All forty-three full positions at size two]
\label{thm:full-two-43}
At $n=2$ the twenty-one classes give exactly $43$ distinct
membership patterns. In $\GG$ the counts at the seven main-sequence
depths are
\begin{equation}
 \begin{array}{c|rrrrrrr|r}
 s&0&1&2&3&4&5&6&\text{Total}\\ \hline
 \text{Full positions}&12&7&7&7&5&1&1&40 .
 \end{array}
 \label{eq:full-two-depths}
\end{equation}
The three positions outside $\GG$ have ambient set
$M_2(\C)\setminus\CC$ and $v=\sqdepth,\bothdepth,3$.
\end{theorem}
\begin{proof}
\emph{The remaining tests.}
In size two $\GG=\CC=\mathcal J=\US$ and $\VS=M_2(\C)$.
Write a member of $\GG$ in the Pauli coordinates of
\eqref{eq:intersections-two-Pauli},
\begin{equation}
 \begin{gathered}
 A=aI_2+(\bm h+\mathrm i\bm g)\cdot\bm\sigma,\qquad
 \bm h=(x,b,z),\quad \bm g=(r,c,t),\qquad
 a\in\R,\quad \bm h,\bm g\in\R^3,\\
 p=(x,z),\qquad q=(r,t),\qquad
 p\cdot q=-bc,\qquad \Delta=xt-zr .
 \end{gathered}
 \label{eq:full-two-pauli}
\end{equation}
The entrywise real and imaginary parts of $A-aI_2$ are
\[
 X_0=x\sigma_x+z\sigma_z+cJ_0,\qquad
 Y=r\sigma_x+t\sigma_z-bJ_0,\qquad
 J_0=\mathrm i\sigma_y .
\]
The two discriminants needed below are
\[
 \gamma=\tfrac12\tr X_0^2=|p|^2-c^2,\qquad
 \delta=\tfrac12\tr\bigl((A-aI_2)^2\bigr)=\gamma+b^2-|q|^2 .
\]
In particular $(A-aI_2)^2=\delta I_2$. For $\bm g=0$ the depth
is $s=6$ if $b=0$ and $s=5$ otherwise. For $\bm g\ne0$ a negative
$\delta$ gives $s=0$, and $\delta=0$ gives one Jordan block of size two,
hence $s=1$ if $a\ne0$ and $s=2$ if $a=0$. For $\delta>0$ use
\cref{thm:QD-cycles}. The non-Hermitian case has $s=4$ precisely when
\begin{equation}
 t=0,\qquad a_{12}a_{21}=x^2+b^2-c^2-r^2>0 .
 \label{eq:full-two-ratio}
\end{equation}
Indeed the diagonal must be real, and then the imaginary part
$2(xr+bc)$ of the product vanishes. Two zero off-diagonal
entries would give a real diagonal matrix. All other
non-Hermitian cases with $\delta>0$ have $s=3$.

For $j$ the exact rule from \eqref{eq:intersections-two-JO-Pauli}
and its reflection proof is
\[
 j=\begin{cases}
 3,&\bm g=0\ \text{or}\ b=0,\\
 2,&p=0,\ c=0\ \text{and the preceding case fails},\\
 1,&\text{otherwise}.
 \end{cases}
\]
Indeed a symmetric orthogonal adjoint witness must be $\pm I_2$
or a reflection, and the first line covers precisely those cases.

To test $v$, complex symmetry gives $v=3$ exactly when $b=c=0$.
Otherwise a real orthogonal transpose witness must reverse a
nonzero multiple of $J_0$ in at least one of $X_0,Y$.
Since $OJ_0O^{\mathsf T}=(\det O)J_0$, it must be a reflection.
It must also preserve both symmetric parts. A reflection
$n_x\sigma_x+n_z\sigma_z$ preserves them precisely when
each nonzero vector among $p,q$ is parallel to $(n_x,n_z)$.
This is possible exactly when $\Delta=0$. Hence for $(b,c)\ne(0,0)$
\begin{equation}
 v=\bothdepth\iff\Delta=0,\qquad
 v=\sqdepth\iff\Delta\ne0.
 \label{eq:full-two-orth-transpose}
\end{equation}

By \eqref{eq:PT-orthogonal-two-test}, $e=3$ exactly when $c=0$
or $Y=0$, and then $u=\bothdepth$. If $e<3$ we have $c\ne0$
and $Y\ne0$. The real conjugation coefficients are precisely
the multiples of $X_0$, since $X_0Y=-YX_0$ and the real
centralizer of the nonscalar $X_0$ is $\R I_2+\R X_0$.
Using $X_0^2=\gamma I_2$ gives
\[
 e=0,\ 1,\ 2\qquad\text{according as}\qquad
 \gamma=0,\ \gamma<0,\ \gamma>0 .
\]
Some nonzero multiple of $X_0$ is orthogonal if and only if $p=0$. Indeed the traceless part of
$X_0^{\mathsf T}X_0$ is $2c(x\sigma_x+z\sigma_z)J_0$.
Thus for $e<3$ the value $u=\bothdepth$ occurs exactly when $p=0$,
and otherwise $u=\sqdepth$.

\emph{Counting the candidates.}
The $47$ interior candidates in \cref{prop:refined-full-bounds}
can also be counted directly. In the next display, each entry is
the number of possible $(j,u,v)$ before the last exclusions.
\begin{equation}
 \begin{array}{c|rrrrrrr|r}
 e\backslash s&0&1&2&3&4&5&6&\text{Total}\\ \hline
 0&3&2&2&0&0&0&0&7\\
 1&4&0&0&0&0&0&0&4\\
 2&3&3&3&3&3&0&0&15\\
 3&4&4&4&4&3&1&1&21\\ \hline
 \text{Total}&14&9&9&7&6&1&1&47
 \end{array}
 \label{eq:full-two-before}
\end{equation}
For $e<3$ we have $\bm g\ne0$. If $p=0$ then $bc=0$, so
$b=0$, $e=1$, $\delta<0$ and $(j,u,v)=(3,\bothdepth,\bothdepth)$.
Otherwise $u=\sqdepth$. If $b=0$, the vector $q$ is nonzero
and perpendicular to $p$, so $j=3$, $v=\sqdepth$, and
$\delta=\gamma-|q|^2$. If $b\ne0$ then $j=1$ and we retain
both choices $\sqdepth,\bothdepth$ for $v$. This gives three
possibilities with $p\ne0$. At $e=0$ the case $j=3$ forces
$\delta<0$, and $\QQ\subseteq\PP$ excludes $s\geq3$.
At $e=1$ the equality $\RR\cap\EE=\RR\cap\PP$ from
\cref{cor:ER-real-collapse} forces $s=0$. At $e=2$ only $s\leq4$ is possible since
$\HH\subseteq\PTO$.

For $e=3$ we have $u=\bothdepth$. Since $\UO$ holds,
the orthogonal product rule identifies the $\JO$ and $\VO$
tests. Thus the possibilities for $(j,v)$ are
$(1,\sqdepth),(2,\bothdepth),(3,\bothdepth),(3,3)$.
Indeed $\PTO\cap\CSym\subseteq\JS$ rules out $(2,3)$.
At $s=4$ the last possibility is excluded by
$\QD\cap\CSym=\RSym$. At the two Hermitian depths only $j=3$
remains and $v$ is fixed. This proves \eqref{eq:full-two-before}.

\emph{Seven exclusions.}
The planar identity $|p|^2|q|^2=(p\cdot q)^2+\Delta^2$ gives
\begin{equation}
 \boxed{|p|^2\delta=(|p|^2+b^2)\gamma-\Delta^2 .}
 \label{eq:full-two-plane}
\end{equation}
For $e=0$ or $e=2$ we have $p\ne0$. At $e=0$ the identity makes
$\delta=0$ equivalent to $v=\bothdepth$. At $e=2$ the condition
$v=\bothdepth$ forces $\delta>0$. These implications exclude,
respectively,
\[
 \begin{array}{c|ccc}
 e=0 & \fullpos{001}{\sqdepth}{\bothdepth}
     & \fullpos{101}{\sqdepth}{\sqdepth}
     & \fullpos{201}{\sqdepth}{\sqdepth}\\[3pt]
 e=2 & \fullpos{021}{\sqdepth}{\bothdepth}
     & \fullpos{121}{\sqdepth}{\bothdepth}
     & \fullpos{221}{\sqdepth}{\bothdepth}.
 \end{array}
\]
The seventh exclusion is $\fullpos{423}{\sqdepth}{\sqdepth}$.
Indeed $s=4$ gives $t=0$ and $\bm g\ne0$, while $j=3$ forces
$b=0$. Since $e=2$, we have $Y\ne0$, hence $r\ne0$.
Now $p\cdot q=-bc$ gives $xr=0$, so $x=0$.
The product in \eqref{eq:full-two-ratio} is $-c^2-r^2<0$.
Subtracting these seven cases gives the upper bounds in
\eqref{eq:full-two-depths}.

\emph{Attainment.}
\Cref{tab:full-two-integers} gives one representative of each
remaining position. Each pair of triples satisfies
$\bm h\cdot\bm g=0$, and substitution into the tests above gives
the indicated exact code. For example, for
$\bm h=(-2,2,0)$ and $\bm g=(1,1,0)$ with $a=0$ we have
$\gamma=3$, $\delta=6$ and $\Delta=0$. The off-diagonal product
is $6$, giving $s=4$. Since $c\ne0$, $Y\ne0$ and $p\ne0$, we get
$e=2$, $u=\sqdepth$. Finally $b\ne0$ and $\Delta=0$ give
$j=1$, $v=\bothdepth$. Thus the position is $\wcode{421S|B}$.
For the three exterior positions take $\wmat{003S|S}$, $N_2$ and
$0_2$, respectively, and add $\mathrm i I_2$ to each. Before the
shift their transpose values are $\sqdepth,\bothdepth,3$.
The shift leaves the transpose equations unchanged and makes
the trace nonreal. Since $\CC=\GG$,
these exhaust the exterior by \cref{tab:gi-ambient}. The total
is $47-7+3=43$.
\end{proof}

\begin{table}[!htbp]\centering\small
\caption{Exact interior positions at size two. In each half,
substitute $a,\bm h,\bm g$ into \eqref{eq:full-two-pauli}.
The codes label positions. Representatives here may differ from
earlier witnesses at the same position.}
\label{tab:full-two-integers}
\setlength{\tabcolsep}{2.5pt}\renewcommand{\arraystretch}{1.28}
\begin{tabular*}{\linewidth}{@{\extracolsep{\fill}}cccc@{\qquad}cccc@{}}
\toprule
Code & $a$ & $\bm h$ & $\bm g$ & Code & $a$ & $\bm h$ & $\bm g$\\
\cmidrule(r){1-4}\cmidrule(l){5-8}
$\wcode{001S|S}$ & $0$ & $(-1,1,0)$ & $(1,1,1)$ & $\wcode{221S|S}$ & $0$ & $(1,-2,2)$ & $(2,2,1)$\\
$\wcode{003S|S}$ & $0$ & $(0,0,1)$ & $(1,1,0)$ & $\wcode{223S|S}$ & $0$ & $(-3,0,3)$ & $(1,4,1)$\\
$\wcode{011S|S}$ & $0$ & $(-1,1,1)$ & $(2,2,0)$ & $\wcode{231B|S}$ & $0$ & $(-1,4,1)$ & $(3,0,3)$\\
$\wcode{011S|B}$ & $0$ & $(-1,1,0)$ & $(2,2,0)$ & $\wcode{232B|B}$ & $0$ & $(0,1,0)$ & $(1,0,0)$\\
$\wcode{013S|S}$ & $0$ & $(0,0,1)$ & $(1,2,0)$ & $\wcode{233B|B}$ & $0$ & $(1,0,0)$ & $(0,1,0)$\\
$\wcode{013B|B}$ & $0$ & $(0,0,0)$ & $(1,1,0)$ & $\wcode{233B|3}$ & $0$ & $(0,0,1)$ & $(1,0,0)$\\
$\wcode{021S|S}$ & $0$ & $(-1,1,2)$ & $(2,2,0)$ & $\wcode{321S|S}$ & $0$ & $(-1,1,1)$ & $(1,1,0)$\\
$\wcode{023S|S}$ & $0$ & $(0,0,2)$ & $(2,1,0)$ & $\wcode{321S|B}$ & $0$ & $(0,-2,2)$ & $(0,1,1)$\\
$\wcode{031B|S}$ & $0$ & $(0,1,1)$ & $(2,0,0)$ & $\wcode{323S|S}$ & $0$ & $(0,0,2)$ & $(1,1,0)$\\
$\wcode{032B|B}$ & $0$ & $(0,1,0)$ & $(1,0,1)$ & $\wcode{331B|S}$ & $0$ & $(0,1,1)$ & $(1,0,0)$\\
$\wcode{033B|B}$ & $0$ & $(0,0,0)$ & $(0,1,0)$ & $\wcode{332B|B}$ & $0$ & $(0,2,0)$ & $(0,0,1)$\\
$\wcode{033B|3}$ & $0$ & $(0,0,0)$ & $(1,0,0)$ & $\wcode{333B|B}$ & $0$ & $(1,0,1)$ & $(0,1,0)$\\
$\wcode{101S|B}$ & $1$ & $(-1,1,0)$ & $(1,1,0)$ & $\wcode{333B|3}$ & $0$ & $(0,0,2)$ & $(1,0,0)$\\
$\wcode{121S|S}$ & $1$ & $(1,-2,2)$ & $(2,2,1)$ & $\wcode{421S|S}$ & $0$ & $(-2,2,1)$ & $(1,1,0)$\\
$\wcode{123S|S}$ & $1$ & $(-3,0,3)$ & $(1,4,1)$ & $\wcode{421S|B}$ & $0$ & $(-2,2,0)$ & $(1,1,0)$\\
$\wcode{131B|S}$ & $1$ & $(-1,4,1)$ & $(3,0,3)$ & $\wcode{431B|S}$ & $0$ & $(0,2,1)$ & $(1,0,0)$\\
$\wcode{132B|B}$ & $1$ & $(0,1,0)$ & $(1,0,0)$ & $\wcode{432B|B}$ & $0$ & $(0,2,0)$ & $(1,0,0)$\\
$\wcode{133B|B}$ & $1$ & $(1,0,0)$ & $(0,1,0)$ & $\wcode{433B|B}$ & $0$ & $(2,0,0)$ & $(0,1,0)$\\
$\wcode{133B|3}$ & $1$ & $(0,0,1)$ & $(1,0,0)$ & $\wcode{533B|B}$ & $0$ & $(0,1,0)$ & $(0,0,0)$\\
$\wcode{201S|B}$ & $0$ & $(-1,1,0)$ & $(1,1,0)$ & $\wcode{633B|3}$ & $0$ & $(0,0,0)$ & $(0,0,0)$\\
\bottomrule
\end{tabular*}
\end{table}
\FloatBarrier

The table uses $\wmat[2]{432B|B}=2\sigma_y+\mathrm i\sigma_x$.
Its square is $3I_2$, whereas the representative
\hyperref[ex:aux-L2]{$\wmat{432B|B}=L_2$} squares to
$2I_2$. The two matrices have the same memberships but different spectra.

\subsection{Exact patterns at size three}
\label{sec:full-three-classification}
Of the $113$ candidates in \cref{tab:refined-full-bounds}, exactly
three fail. All three have a positive diagonal metric and fail the
real invertible conjugation test. We first determine why these
combinations are impossible, then construct all the other positions.

\begin{proposition}[Two restrictions from a positive diagonal metric]
\label{prop:three-diagonal-obstructions}
In every dimension,
\begin{equation}
 \boxed{\QD\cap\VO\subseteq\EE.}
 \label{eq:qd-vo-er}
\end{equation}
For $n\leq3$ we also have
\begin{equation}
 \boxed{(\QD\setminus\HH)\cap\JS\subseteq\PP.}
 \label{eq:qd-js-three}
\end{equation}
\end{proposition}
\begin{proof}
Suppose $D>0$ is diagonal and $DA=A^\dagger D$. Write
$L=D^{1/2}$ and $H=LAL^{-1}=H^\dagger$. For the first assertion
let $AV=VA^{\mathsf T}$ with $V$ real orthogonal. Then
\[
 H(LVL)=(LVL)H^{\mathsf T}=(LVL)H^* .
\]
Since $L$ is real, the coefficient for $A$ is
$L^{-1}(LVL)L=VD$. Indeed $A^{\mathsf T}D=DA^*$, so
$A(VD)=(VD)A^*$. Only real invertibility of $V$ was needed.

For the second assertion let $M$ be a real symmetric orthogonal
adjoint witness. Then $MA=A^\dagger M$, and the real symmetric
matrix $C=L^{-1}ML^{-1}$ commutes with $H$. If $C$ is scalar,
$M$ is a real multiple of $D$ and $M^2=I$ forces $M=\pm I$.
This would make $A$ Hermitian. Thus $C$ has at least two distinct
eigenvalues. Its real orthogonal eigenspace decomposition reduces
$H$ to Hermitian blocks of size at most two when $n\leq3$.

On each block diagonalize the real symmetric part by a real
orthogonal matrix. The imaginary part is real skew-symmetric.
In dimension two the reflection $\diag(1,-1)$ fixes the diagonal
part and reverses the skew part. On a line take $1$. Returning
to the original basis gives a real orthogonal involution $\mathcal P_H$
with $H\mathcal P_H=\mathcal P_H H^*$. Hence $\mathcal P=L^{-1}\mathcal P_H L$ is a real
involutory parity for $A$. It need not be orthogonal.
\end{proof}

\begin{theorem}[All 110 full positions at size three]
\label{thm:full-three-110}
Of the $109$ interior candidates and four exterior candidates at
$n=3$, precisely the following three interior words are impossible:
\begin{equation}
 \boxed{\fullpos{400}{\bcode{0}}{\bothdepth},\qquad
        \fullpos{401}{\sqdepth}{\bothdepth},\qquad
        \fullpos{403}{\sqdepth}{\sqdepth}.}
 \label{eq:three-impossible}
\end{equation}
The first two never occur in any size. The third has minimum size four.
The numbers inside $\GG$ are
\[
 \begin{array}{c|rrrrrrr|r}
 s&0&1&2&3&4&5&6&\text{Total}\\ \hline
 \text{Candidates}&28&20&20&20&18&2&1&109\\
 \text{Realized}&28&20&20&20&15&2&1&106
 \end{array}
\]
All four exterior positions have ambient set $M_3(\C)\setminus\CC$
and $v=\varnothing,\sqdepth,\bothdepth,3$. In particular,
$N_{21}(3)=106+4=110$. Exactly $67$ full positions first occur
at this size.
\end{theorem}

\begin{table}[!htbp]
\centering\small
\caption{The complete interior catalogue at size three. Fix the exact
values $(e,j,u)$ on the left and $v$ at the top. Each listed digit
is one allowed value of $s$. A dash means no value is possible.
For example, the double-frame column in the first row admits
$s=0,1,2,3$ and excludes $s=4$.}
\label{tab:three-full-codes}
\renewcommand{\arraystretch}{1.17}
\begin{tabular*}{.96\linewidth}{@{\extracolsep{\fill}}cccccccr@{}}
\toprule
 & & & \multicolumn{4}{c}{Allowed $s$ for the indicated $v$} &\\
\cmidrule(lr){4-7}
$e$ & $j$ & $u$ & $\varnothing$ & $\sqdepth$ & $\bothdepth$ & $3$ & Count\\\midrule
$0$ & $0$ & $0$ & $0,1,2,3,4$ & $0,1,2,3,4$ & $0,1,2,3$ & $0,1,2,3$ & 18\\
$0$ & $0$ & $\sqdepth$ & $0,1,2,3,4$ & -- & -- & -- & 5\\
$0$ & $1$ & $\sqdepth$ & -- & $0,1,2,3,4$ & $0,1,2,3$ & -- & 9\\
$0$ & $3$ & $\sqdepth$ & -- & $0,1,2,3,5$ & -- & -- & 5\\
\midrule
$1$ & $0$ & $0$ & $0$ & $0$ & $0$ & -- & 3\\
$1$ & $0$ & $\sqdepth$ & $0$ & -- & -- & -- & 1\\
$1$ & $1$ & $\sqdepth$ & -- & $0$ & $0$ & -- & 2\\
$1$ & $3$ & $\sqdepth$ & -- & $0$ & -- & -- & 1\\
$1$ & $3$ & $\bothdepth$ & -- & -- & $0$ & -- & 1\\
\midrule
$2$ & $0$ & $0$ & $0,1,2,3,4$ & $0,1,2,3,4$ & $0,1,2,3,4$ & -- & 15\\
$2$ & $0$ & $\sqdepth$ & $0,1,2,3,4$ & -- & -- & -- & 5\\
$2$ & $1$ & $\sqdepth$ & -- & $0,1,2,3,4$ & $0,1,2,3,4$ & -- & 10\\
$2$ & $3$ & $\sqdepth$ & -- & $0,1,2,3,4$ & -- & -- & 5\\
\midrule
$3$ & $0$ & $\bothdepth$ & $0,1,2,3,4$ & -- & -- & -- & 5\\
$3$ & $1$ & $\bothdepth$ & -- & $0,1,2,3,4$ & -- & -- & 5\\
$3$ & $2$ & $\bothdepth$ & -- & -- & $0,1,2,3,4$ & -- & 5\\
$3$ & $3$ & $\bothdepth$ & -- & -- & $0,1,2,3,4,5$ & $0,1,2,3,6$ & 11\\
\midrule
\multicolumn{7}{r}{Total inside $\GG$} & 106\\
\bottomrule
\end{tabular*}
\end{table}
\begin{proof}
\emph{Necessity.}
Enumerate the candidates by the finite sum of
\cref{prop:refined-full-bounds}. At $s=4,e=0$, the first two
words of \eqref{eq:three-impossible} violate \eqref{eq:qd-vo-er},
and the third violates \eqref{eq:qd-js-three}. Deleting these three
gives \cref{tab:three-full-codes}. All three changes are in the
$s=4$ row. In particular the gap between $3$ and $5$ in the
$(e,j,u,v)=(0,3,\sqdepth,\sqdepth)$ entry is essential.
The hypothesis $A\notin\HH$ in \eqref{eq:qd-js-three} cannot be
dropped, as $\wcode{503S|S}$ illustrates.

\emph{Inherited positions and plan of the construction.}
Adjoin the scalar $11$ to each of the forty matrices of
\cref{tab:full-two-integers}. Their eigenvalues are
$a\pm\sqrt\delta$ in the notation of \eqref{eq:full-two-pauli}.
In the printed table $|a|\leq1$ and $|\bm h|^2\leq18$, so the
real eigenvalues all lie below $11$. Thus \cref{sec:witness-extension-rule}
preserves each full position. The remaining cases divide as follows.
\[
\begin{array}{l|rrrr}
 \text{Interior sector}&\text{Candidates}&\text{Excluded}&
                    \text{Inherited}&\text{New at three}\\\hline
 j=0,\ s<4 &44&0&0&44\\
 j=0,\ s=4 &9&1&0&8\\
 j>0,\ e=0 &16&2&4&10\\
 j>0,\ e=1,2 &19&0&15&4\\
 j>0,\ e=3 &21&0&21&0\\\hline
 \text{Total}&109&3&40&66
\end{array}
\]
There is no case $j=0,s>4$ since $\HH\subseteq\mathcal J$.
Throughout the constructions write $A=X+\mathrm iY$ with $X,Y$
real, $\zeta=(3+4\mathrm i)/5$, and let $D_k(z)$ be the identity
with its $k$th diagonal entry replaced by $z$. For $|z|=1$ write
$D_k(z)[A]=D_k(z)AD_k(z)^\dagger$. Such a change preserves
unitary equivalence tests and the diagonal metric condition.
The real witness tests must be checked again.

\paragraph{Forty-four positions with \texorpdfstring{$j=0$ and $s<4$}{j=0 and s below 4}.}
We give the witnesses for $s=0,2,3$ together. All ten examples
with $s=2$ have a defective double zero, so a translation by $I_3$
will supply the ten positions with $s=1$. We use $W_k$ from
\cref{tab:small-catalogue-three-witnesses} only to specify matrix
entries. None of the catalogue conclusions is needed here.

Set $p=(1,1,-1)^{\mathsf T}$ and
$V=I_3+(\mathrm i-1)pp^{\mathsf T}/3$. This unitary acts by
$\mathrm i$ on the line through $p$ and by $1$ on its orthogonal
complement. Write $V[A]=VAV^\dagger$. The remaining matrices are
\[
\begin{gathered}
 A_0=\begin{psmallmatrix}\mathrm i&1&0\\-1&-\mathrm i&0\\0&0&0\end{psmallmatrix},
 \quad R_B=\begin{psmallmatrix}3&0&0\\0&5&4\\0&4&5\end{psmallmatrix},
 \quad R_S=\begin{psmallmatrix}4&0&0\\2&4&0\\5&0&4\end{psmallmatrix},
 \quad L_a=R_a A_0R_a^{-1}\quad(a=B,S),\\[3pt]
 C_B=\mathrm i\begin{psmallmatrix}0&4&-4\\2&0&4\\1&2&0\end{psmallmatrix},
 \quad C_S=\begin{psmallmatrix}0&-1&-\mathrm i\\1&0&-1\\0&0&0\end{psmallmatrix},
 \quad T_b=\begin{psmallmatrix}0&1&\mathrm i\\0&0&b\\0&0&1\end{psmallmatrix}
 \quad(b=1,2).
\end{gathered}
\]
Let $T_\star$ be the triangular matrix in
\eqref{eq:UA-PT-separation-three}, and let $E_{kl}$ denote a matrix unit.
\begin{center}\small
\setlength{\tabcolsep}{2pt}
\renewcommand{\arraystretch}{1.35}
\begin{tabular*}{\linewidth}{@{\extracolsep{\fill}}clclcl@{}}
\toprule
\multicolumn{2}{c}{$s=0$}&\multicolumn{2}{c}{$s=2$}&\multicolumn{2}{c}{$s=3$}\\
\cmidrule(lr){1-2}\cmidrule(lr){3-4}\cmidrule(lr){5-6}
Code & Matrix & Code & Matrix & Code & Matrix\\\midrule
$\wcode{0000|-}$ & $W_1$ & $\wcode{2000|-}$ & $D_1(\zeta)[T_2]$ & $\wcode{3000|-}$ & $W_{16}$\\
$\wcode{0000|3}$ & $W_2$ & $\wcode{2000|3}$ & $W_{10}$ & $\wcode{3000|3}$ & $W_{17}$\\
$\wcode{0000|B}$ & $D_1(\mathrm i)[W_2]$ & $\wcode{2000|B}$ & $D_1(\mathrm i)[W_{10}]$ & $\wcode{3000|B}$ & $V[W_{17}]$\\
$\wcode{0000|S}$ & $D_1(\zeta)[W_2]$ & $\wcode{2000|S}$ & $D_1(\zeta)[W_{10}]$ & $\wcode{3000|S}$ & $D_1(\zeta)[W_{17}]$\\
$\wcode{000S|-}$ & $W_3$ & $\wcode{200S|-}$ & $D_1(\zeta)[W_{14}]$ & $\wcode{300S|-}$ & $W_{18}$\\
$\wcode{0200|-}$ & $W_6$ & $\wcode{2200|-}$ & $T_2$ & $\wcode{3200|-}$ & $W_{21}$\\
$\wcode{0200|B}$ & $C_B$ & $\wcode{2200|B}$ & $D_3(\mathrm i)[W_{10}]$ & $\wcode{3200|B}$ & $D_1(\mathrm i)[W_{17}]$\\
$\wcode{0200|S}$ & $C_S$ & $\wcode{2200|S}$ & $T_1$ & $\wcode{3200|S}$ & $T_\star$\\
$\wcode{020S|-}$ & $W_7$ & $\wcode{220S|-}$ & $W_{14}$ & $\wcode{320S|-}$ & $W_{22}$\\
$\wcode{030B|-}$ & $W_8$ & $\wcode{230B|-}$ & $W_{15}+E_{22}$ & $\wcode{330B|-}$ & $W_{23}$\\
$\wcode{0100|-}$ & $W_4$ & & & &\\
$\wcode{0100|B}$ & $L_B$ & & & &\\
$\wcode{0100|S}$ & $L_S$ & & & &\\
$\wcode{010S|-}$ & $W_5$ & & & &\\
\bottomrule
\end{tabular*}
\end{center}

\emph{Spectral tests.}
Expansion of $\det(tI-A)$ in the first column gives
$(t-a)(t^2+b)$ with $a\in\{0,1,3\}$ and $b\in\{1,2,4,12\}$.
In the middle column it gives $t^2(t-1)$ with $\rank A=2$ in
every row. Thus the Jordan block at zero has size two, giving $s=2$.
In the last column the spectra are $\{-1,0,2\}$, $\{-1,0,1\}$ or
$\{1,2,3\}$. Each matrix has either a nonreal diagonal entry or
an unpaired off-diagonal entry, excluding a positive diagonal metric.
This proves the three claimed depths and membership in $\GG$.

\emph{The unitary exclusions.}
Two scalars suffice for these witnesses. Put
\[
 \mtr=\operatorname{Im}\tr(A^2A^\dagger),\qquad
 c=\det(AA^\dagger-A^\dagger A).
\]
Conjugation reverses $\mtr$, and transposition takes the commutator
to its negative transpose, reversing $c$ at size three. Both
scalars are invariant under unitary similarity. Thus $\mtr\ne0$
excludes $\UA$, and $c\ne0$ excludes $\VT$. In the order of rows
above, multiplication gives the following lists. The last four
entries at $s=0$ occupy the second line.
{\small\[
\begin{array}{cll}
s &\mtr&c\\ \hline
0&(-2,8,8,8,0,-4,-108,2,0,0)&(56,0,0,0,-200,-36,0,0,-200,-4)\\
 &(11,-3200/81,25/8,0)&(-121,0,0,968)\\
2&(-2,8,8,8,0,-2,8,-1,0,0)&(-15,0,0,0,-2,-15,0,0,-2,-12)\\
3&(-3,-32,-32,-32,0,3,-32,-1,0,0)&(-27,0,0,0,-90,9,0,0,54,18)
\end{array}
\]}
In size three $\mathcal J\subseteq\UA$ by \cref{prop:UA-position},
and hence $\mathcal J\subseteq\VT$ by \eqref{eq:UA-J-UET-intersection}.
Every row has $\mtr\ne0$ or $c\ne0$, so $j=0$ throughout.

\emph{Real conjugation.}
For $A=X+\mathrm iY$, solve $XQ=QX$, $YQ=-QY$ over $\R$.
In the $e=0$ rows the space is zero except for
$\wcode{2000|-}$ and $\wcode{200S|-}$, where the respective spaces are
$\R(E_{13}-E_{12}/2)$ and $\R E_{13}$. Both consist of singular
matrices. To reproduce the reduction, stack
$X\otimes I-I\otimes X^{\mathsf T}$ above
$Y\otimes I+I\otimes Y^{\mathsf T}$ and take the kernel in row order.

In the last four rows at $s=0$, $L_B,L_S$ are real-similar to $A_0$.
The other two are real-similar to $A_0+3E_{33}$ by the respective
changes of basis
\[
 W_k=R_k(A_0+3E_{33})R_k^{-1},\qquad
 R_4=\begin{psmallmatrix}0&0&1\\0&1&0\\-1&0&1\end{psmallmatrix},
 \quad R_5=\begin{psmallmatrix}1&0&0\\0&1&0\\1&-1&1\end{psmallmatrix}.
\]
In both block models the spectra of the plane and the line are
disjoint even after conjugation. The coefficient on the plane
must commute with $J_0=\left(\begin{smallmatrix}0&1\\-1&0\end{smallmatrix}\right)$
and anticommute with $\diag(1,-1)$. All solutions therefore have
the form $tJ_0\oplus b$ with $t,b\in\R$. They are invertible for
$tb\ne0$, but their square on the plane is $-t^2I_2$. This proves $e=1$.

The $e=3$ matrices are real. For $e=2$ the next array gives real
involutions $\mathcal P$ in the order of rows six through nine
of each column. The equations $\mathcal P^2=I$ and
$A\mathcal P=\mathcal P A^*$ follow by multiplication. Write
$\mathcal P_b=\left(\begin{smallmatrix}-1&0&2b\\0&-1&2b\\0&0&1\end{smallmatrix}\right)$.
\[
\renewcommand{\arraystretch}{1.45}
\begin{array}{ccc}
s=0&s=2&s=3\\ \hline
\begin{psmallmatrix}-1&2&0\\0&1&0\\0&0&-1\end{psmallmatrix}
 &\mathcal P_2&\begin{psmallmatrix}1&-2&0\\0&-1&0\\0&0&-1\end{psmallmatrix}\\[5pt]
\begin{psmallmatrix}0&0&-2\\0&1&0\\-1/2&0&0\end{psmallmatrix}
 &\begin{psmallmatrix}1&0&0\\2&0&1\\-2&1&0\end{psmallmatrix}
 &\begin{psmallmatrix}3&-2&-2\\2&-1&-2\\2&-2&-1\end{psmallmatrix}\\[5pt]
\begin{psmallmatrix}-1&0&2\\0&-1&0\\0&0&1\end{psmallmatrix}
 &\mathcal P_1&\begin{psmallmatrix}1&0&-1\\0&1&-2\\0&0&-1\end{psmallmatrix}\\[5pt]
\begin{psmallmatrix}-1&0&0\\2&1&-2\\0&0&-1\end{psmallmatrix}
 &\begin{psmallmatrix}1&0&0\\0&1&-2\\0&0&-1\end{psmallmatrix}
 &\begin{psmallmatrix}1&0&0\\-2&-1&0\\0&0&-1\end{psmallmatrix}
\end{array}
\]
To exclude orthogonal parity here it remains to rule out $\UO$,
since $\PTO\subseteq\UO$. The rows with $\mtr\ne0$ already fail $\UA$.
For the ninth row of each column the additional equations
$X^{\mathsf T}Q=QX^{\mathsf T}$ and
$Y^{\mathsf T}Q=-QY^{\mathsf T}$ reduce the real kernel to zero.
Every orthogonal solution would satisfy both equations by transposition.

\emph{The remaining antiunitary tests.}
Orthogonal parity gives both arms at $e=3$. In the rows with
$\mtr=0$ and $e<3$ the orthogonal arm is excluded by the preceding
argument for $e=2$, by noninvertibility for $e=0$, and by the
real matched equations for $W_5$ (again the kernel is zero).
For the symmetric arm one can take the following symmetric unitary
coefficients solving $AU=UA^*$. Use
$F(a,b,d)=\left(\begin{smallmatrix}a&b\\b&d\end{smallmatrix}\right)\oplus1$.
\[
\begin{array}{c|c@{\qquad}c|c}
 A&U&A&U\\ \hline
 W_3&F((-2-\mathrm i)/5,(2-4\mathrm i)/5,(-2-\mathrm i)/5)
 & W_{14}&\diag(-1,-\mathrm i,1)\\
 W_5&F((1-\mathrm i)/2,(-1-\mathrm i)/2,(1-\mathrm i)/2)
 & W_{22}&\diag(-1,\mathrm i,1)\\
 W_7&F((-2-\mathrm i)/5,(4+2\mathrm i)/5,(2+\mathrm i)/5)
 & &\\
 W_{18}&F((-1+2\mathrm i)/5,(2-4\mathrm i)/5,(1-2\mathrm i)/5)
 & &
\end{array}
\]
For $D_1(\zeta)[W_{14}]$ use $D_1(\zeta)UD_1(\zeta)^{\mathsf T}$
with the coefficient of $W_{14}$. This completes the $u$ test.

\emph{Transposition.}
The three $v=3$ matrices are symmetric. For any unitary $D$
and symmetric $W$, the matrix $DWD^\dagger$ has symmetric
unitary transpose coefficient $DD^{\mathsf T}$. This coefficient
is real for $D=D_k(\mathrm i)$ and for $D=V$, since $VV^{\mathsf T}=
I-2pp^{\mathsf T}/3$. For $L_B$ use $\diag(1,-1,1)$ and for $C_B$
use the coordinate reversal. All these matrices with $v=\bothdepth$
are nonsymmetric, as required.

For the three $D_1(\zeta)$ transforms of symmetric matrices
take $D_1(\zeta)D_1(\zeta)^{\mathsf T}$ as above.
For $T_\star$ use \eqref{eq:UA-PT-certificate-three}. The following
symmetric matrices solve $AZ=ZA^{\mathsf T}$ for $L_S,C_S,T_1$,
respectively, and are unitary upon division by $\sqrt{41},\sqrt3,2$,
where $t=(1+\mathrm i\sqrt3)/2$.
\[
 \begin{psmallmatrix}-4&0&-5\\0&5-4\mathrm i&0\\-5&0&4\end{psmallmatrix},
 \qquad
 \begin{psmallmatrix}-t&\mathrm i(1-t)&1\\\mathrm i(1-t)&t&-\mathrm i\\1&-\mathrm i&1\end{psmallmatrix},
 \qquad
 \begin{psmallmatrix}0&-1-\mathrm i&1+\mathrm i\\-1-\mathrm i&1&1\\1+\mathrm i&1&1\end{psmallmatrix}.
\]
For every entry marked $v=\sqdepth$, impose the two matched
equations $AZ=ZA^{\mathsf T}$ and $A^\dagger Z=ZA^*$ over $\R$.
Stack the real and imaginary parts of
$A\otimes I-I\otimes A$ and
$A^\dagger\otimes I-I\otimes A^\dagger$.
The kernel has dimension zero except for $\wcode{0000|S}$,
where it is $\R E_{33}$. This excludes all real orthogonal solutions.
The remaining entries have $c\ne0$.

Finally, adding $I_3$ to the ten middle entries leaves the
intertwining equations unchanged and moves the defective block
from zero to one, giving $s=1$. Thus $14+10+10+10=44$ distinct
full positions occur. The exact reductions can also be checked by
\texttt{anc/\allowbreak three\_j.py}.

\paragraph{Eight positions with a diagonal metric and no unitary adjoint witness.}
Use $C,B$ for the first and second matrices of
\eqref{eq:H-neighbour-three}, respectively, and $T$ for
\eqref{eq:hierarchy-diagonal-triangle}. Then $F=T-\diag(0,1,2)$ is the
matrix $B_{12}$ of \eqref{eq:optimal-F}.
The eight matrices are
\[
\begin{array}{c|ccccc}
 A&T&F&C&D_1(\mathrm i)[C]&D_1(\zeta)[C]\\ \hline
 \text{Code}&\wcode{4000|-}&\wcode{4200|-}&\wcode{4200|B}
 &\wcode{4200|S}&\wcode{4000|S}
\end{array}
\qquad
\begin{array}{c|c}
 A&\text{Code}\\ \hline
 B&\wcode{430B|-}\\
 D_1(\zeta)[B]&\wcode{400S|-}\\
 D_2(\zeta)[B]&\wcode{420S|-}
\end{array}
\]
All have $s=4$. The metrics for $T,F$ are $\diag(1,2,3)$,
and those for the $C,B$ families are $\diag(1,2,4)$ and
$\diag(1,2,2)$. With $\mtr,c$ as above the four seeds give
\[
 \begin{array}{c|rrrr}
 &T&F&C&B\\ \hline
 \mtr&2&2&3&0\\
 c&132&144&0&3
 \end{array}
\]
Here $\tr([A,A^\dagger]^3)=3c$ since the commutator is traceless.
Consequently $j=0$ throughout. The two unitary tests on $C$
give $u=0$ and membership in $\VS$, and those on $B$ give
membership in $\US$ and $v=\varnothing$. For $C$ the reversal
implements transposition, and $B$ is real. Their unitary transforms
inherit these tests.

For $F$ the real diagonal similarity makes it $\mathrm i$ times
a real skew-symmetric matrix. Orthogonal reduction of that skew
matrix to a plane and a line gives a reflection reversing it.
Undoing the similarity gives real parity, and $\mtr\ne0$ excludes
orthogonal parity. Thus $e=2$. The matrices $T,C,B$ have already
been checked in the cited constructions. For $D_1(\zeta)[C]$
and $D_1(\zeta)[B]$ the determinants of $[X,Y]$ are respectively
$27648/625$ and $-1536/625$. Both exclude $\EE$ in odd size because a real
conjugation coefficient must reverse this commutator. In the first
case \eqref{eq:qd-vo-er} also excludes $\VO$.

For $D_1(\mathrm i)[C]$ the real involution
\[
 \mathcal P=\tfrac13\begin{pmatrix}3&0&0\\0&-1&4\\0&2&1\end{pmatrix}
\]
commutes with $X$ and anticommutes with $Y$. A real orthogonal
transpose coefficient would simultaneously take $X,Y$ to
$X^{\mathsf T},Y^{\mathsf T}$ by similarity. This reverses
$\tr([X,Y]X^{\mathsf T})$, which here equals $7$, excluding $\VO$.
For $D_2(\zeta)[B]$ take
\[
 \mathcal P=I-B^2/3+B/\sqrt3 .
\]
Since $B^3=3B$, this is an involution. Multiplication gives
$A\mathcal P=\mathcal P A^*$ and
$\tr((X+X^{\mathsf T})(Y+Y^{\mathsf T}))=-72/25$.
An orthogonal conjugation coefficient would preserve the first
factor and reverse the second. This excludes $\UO$ and proves
$e=2,u=\sqdepth$.

\paragraph{No real invertible conjugation coefficient, with an adjoint witness.}
For $e=0$ and $j>0$ there are sixteen candidates.
Four extend from size two, namely $\wcode{001S|S}$,
$\wcode{003S|S}$, $\wcode{101S|B}$ and $\wcode{201S|B}$.
Two are excluded by \cref{prop:three-diagonal-obstructions}.
We construct the other ten. For each, membership in $\mathcal J$
implies membership in $\US$ and $\VS$ by \cref{prop:UA-position},
\eqref{eq:UA-J-UET-intersection} and \cref{prop:diamond-V}.
Failure of $\EE$ excludes $\UO$, so $u=\sqdepth$.
The real orthogonal product rule then precludes simultaneous
membership in $\JO$ and $\VO$.

Two quick tests will be useful. An invertible real coefficient
commuting with $X$ and anticommuting with $Y$ would conjugate
both $Y$ and $[X,Y]$ to their negatives. In odd size either
$\det Y\ne0$ or $\det[X,Y]\ne0$ therefore suffices for $e=0$.
We use the matrices $W_k$ in \cref{tab:small-catalogue-three-witnesses}
only for their entries and check their memberships here.

\emph{Four positions with a real symmetric adjoint witness.}
The representatives are
\[
 \begin{array}{c|cccc}
 A&W_{12}&W_{12}+I_3&W_{20}&W_{24}\\ \hline
 \det[X,Y]&2&2&512&2164\\
 \text{Code}&\wcode{203S|S}&\wcode{103S|S}&
 \wcode{303S|S}&\wcode{503S|S}
 \end{array}
\]
Indeed $M=\diag(1,1,-1)$ satisfies $AM=MA^\dagger$ for the
first three and $W_{24}$ is Hermitian. Thus $j=3$ and the
orthogonal product rule gives $v=\sqdepth$.
Direct calculation gives $\chi_{W_{12}}(t)=t^2(t-1)$ and
$\rank W_{12}=2$. The size-two Jordan block is at zero
and moves to one under the shift. For $W_{20}$ the polynomial
$t^3-32t^2+258t-332$ has discriminant $2313392>0$, so its
three roots are real and distinct. The product of opposite
entries in positions $(1,3),(3,1)$ is $-1$, excluding $\QD$.
Finally $W_{24}$ has nonreal entries.

\emph{Two positions with a real orthogonal transpose witness.}
For $c=\mathrm i,1$ take
\[
 A(c)=\begin{pmatrix}
 -\mathrm i&-c&0\\-c&0&-\mathrm i/c\\0&\mathrm i/c&\mathrm i
 \end{pmatrix},\qquad
 U=\begin{pmatrix}0&0&-1\\0&\mathrm i&0\\1&0&0\end{pmatrix},
 \qquad V=\diag(1,1,-1).
\]
Multiplication gives $A(c)U=UA(c)^\dagger$,
$A(c)V=VA(c)^{\mathsf T}$ and $\det Y=-1$ in both cases.
Hence $j=1$ and $v=\bothdepth$ since $A(c)$ is not symmetric.
The characteristic polynomials are $t(t^2+3)$ and $t(t^2-1)$,
respectively. The nonreal diagonal excludes $\QD$ in the second
case. These give $\wcode{001S|B}$ and $\wcode{301S|B}$.

\emph{Two defective positions without either real orthogonal witness.}
Use the mutually orthogonal columns
\[
 h=(1,\mathrm i,1)^{\mathsf T},\quad
 x=(1,-\mathrm i,0)^{\mathsf T},\quad
 y=(1,\mathrm i,-2)^{\mathsf T},\qquad
 A=hh^\dagger+\mathrm ixy^\dagger .
\]
Normalizing the three columns gives the unitary reduction
$[3]\oplus\mathrm i\sqrt{12}\,N_2$. This puts $A$ in
$\mathcal J$ by the size-two equality $\GG=\mathcal J$,
and $\det Y=3$ excludes $\EE$.
The kernels of $A,A^\dagger,A^{\mathsf T}$ are the lines
spanned by $x,y,y^*$, respectively. A real orthogonal
intertwiner would take the second or third line to the first
and preserve the quadratic form $z^{\mathsf T}z$. Yet
$x^{\mathsf T}x=0$ and $y^{\mathsf T}y=(y^*)^{\mathsf T}y^*=4$.
Hence both real orthogonal tests fail. The matrices $A,A+I_3$
give $\wcode{201S|S},\wcode{101S|S}$, since a real shift
preserves all the intertwining equations.

\emph{Two non-Hermitian positions with simple real spectrum.}
First take $W_{19}$, whose eigenvalues are $-5,0,10$.
Its $(1,2)$ entry is nonzero and its $(2,1)$ entry vanishes,
excluding $\QD$. With $q=(3-4\mathrm i)/5$, the vector
$(q,0,1)^{\mathsf T}$ is an eigenvector of both $W_{19}$
and $W_{19}^\dagger$ at $10$. Its orthogonal complement
gives a two-dimensional reducing block with eigenvalues
$-5,0$, so again $W_{19}\in\mathcal J$.
At $-5$ the adjoint eigenline is spanned by the real second
coordinate vector, whereas the original eigenline is spanned
by $(-q,\mathrm i q,1)^{\mathsf T}$ and contains no nonzero
real vector. This excludes $\JO$.
The real part $X$ has distinct eigenvalues $-5,2,8$.
Its real commutant consists of $R=aI_3+bX+cX^2$.
The $(1,2),(1,3),(3,2)$ entries of $RY+YR$ have coefficient
matrix in $a,b,c$ given by
\[
 \begin{pmatrix}-10&25&-205\\-8&-40&-272\\6&-15&-21\end{pmatrix},
 \qquad\det=-86400 .
\]
This proves $e=0$. For $\VO$, a real orthogonal intertwiner
would take the same second coordinate vector, now an eigenvector
of $W_{19}^{\mathsf T}$ at $-5$, to the same nonreal line.
Thus $W_{19}$ gives $\wcode{301S|S}$.

For $\wcode{401S|S}$ put
\[
 D=\diag(1,2,3),\qquad z=(1,\mathrm i,1+\mathrm i)^{\mathsf T},
 \qquad M=2I_3-zz^\dagger,\qquad A=DM .
\]
Since $z^\dagger z=4$, $M^2=4I_3$ and $M/2$ is a unitary
adjoint witness. The positive diagonal metric $D^{-1}$
gives $s=4$ since $DM\ne MD$. Direct calculation yields
$\det[X,Y]=-336$, so $e=0$.
By \cref{prop:three-diagonal-obstructions} this excludes $\VO$.
A real orthogonal adjoint witness would conjugate $Y$ to
$-Y^{\mathsf T}$ and hence $Y+Y^{\mathsf T}$ to its negative.
But $\det(Y+Y^{\mathsf T})=4$, which excludes $\JO$. This gives
$j=1$ and $v=\sqdepth$.

\paragraph{Four further positions with real parity and an adjoint witness.}
Among the nineteen candidates with $e\in\{1,2\}$ and $j>0$,
fifteen occur at size two. The following two constructions realize
the other four, all with $e=2$.

\emph{A real orthogonal transpose witness.}
For $q=1+3\mathrm i$, $r=3+\mathrm i$ and $d\in\R$, put
\[
 A_d=\begin{pmatrix}0&q&0\\ q&d&r\\0&-r&0\end{pmatrix},
 \qquad
 \mathcal P=\frac14\begin{pmatrix}-5&0&-3\\0&4&0\\3&0&5\end{pmatrix},
 \qquad V=\diag(1,1,-1).
\]
Direct multiplication gives $\mathcal P^2=I$,
$A_d\mathcal P=\mathcal P A_d^*$ and
$A_dV=V A_d^{\mathsf T}$. The last relation, together with
$A_d^{\mathsf T}\ne A_d$ and $\VT=\VS$ at size three,
gives $v=\bothdepth$.

To see the symmetric unitary conjugation symmetry, put the
coordinates in order $(1,3,2)$. Then
\[
 A_d\ \longmapsto\
 \begin{pmatrix}0_{2\times2}&a\\ b^\dagger&d\end{pmatrix},
 \qquad
 a=\binom{q}{-r},\quad b=\binom{q^*}{r^*}.
\]
The Gram matrix of $a,b$ is real since
$b^\dagger a=q^2-r^2=-16$. Gram--Schmidt on this plane gives
an orthonormal basis in which both vectors have real coordinates.
Keeping the last coordinate fixed therefore makes the entire matrix
real by a unitary change of basis. Hence $A_d\in\US$.

Write $A_d=X+\mathrm iY$ in the original order. An orthogonal
conjugation witness would preserve $X+X^{\mathsf T}$ and reverse
$Y+Y^{\mathsf T}$ by similarity. This would force the trace of
their product to vanish, whereas
\[
 \tr\bigl((X+X^{\mathsf T})(Y+Y^{\mathsf T})\bigr)=24 .
\]
Thus $A_d\notin\UO$, so $u=\sqdepth$ and $e=2$.
The unitary product rule gives $A_d\in\mathcal J$, and the
orthogonal product rule excludes $\JO$ since $A_d\in\VO$.
Consequently $j=1$.

The characteristic polynomial is
$\lambda(\lambda^2-d\lambda+16)$. The columns
$e_1,A_de_1,A_d^2 e_1$ have determinant $-q^2r\ne0$, so
the double root at $d=8$ has one Jordan block of size two.
Shifting this root from $4$ to $0$ preserves the four symmetry
coordinates. We obtain
\[
 A_0:\ \wcode{021S|B},\qquad
 A_8:\ \wcode{121S|B},\qquad
 A_8-4I:\ \wcode{221S|B}.
\]

\emph{A positive diagonal metric and a symmetric orthogonal adjoint witness.}
Let $z=1+\mathrm i$, $a=(1,2,0)^{\mathsf T}$,
$b=(2,1,0)^{\mathsf T}$, $w=(1,-2,0)^{\mathsf T}$, and set
\[
 A=z\,a e_3^{\mathsf T}+z^*e_3 b^{\mathsf T}
   =\begin{pmatrix}0&0&z\\0&0&2z\\2z^*&z^*&0\end{pmatrix}.
\]
The diagonal matrix $D=\diag(4,1,2)$ satisfies $DA=A^\dagger D$.
Since $A$ is non-Hermitian this gives $s=4$. The permutation
matrix $O$ exchanging the first two coordinates satisfies
$AO=OA^\dagger$, giving $j=3$.

Write $A=X+\mathrm iY$. In the real basis $(a/2,e_3,w)$ the
two matrices are respectively
\[
 \begin{pmatrix}0&2\\2&0\end{pmatrix}\oplus[0],
 \qquad
 \begin{pmatrix}0&2\\-2&0\end{pmatrix}\oplus[0].
\]
Exchanging the first two basis vectors and fixing $w$ gives a
real involutory parity. To exclude an orthogonal conjugation witness,
observe that commutation with $X$ preserves both $\ker X=\R w$
and $\operatorname{im}X=\operatorname{span}_{\R}\{a,e_3\}$.
An orthogonal witness would then preserve the line spanned by the
orthogonal projection of $w$ onto this plane. The projection is
$-3a/5$, so the witness must act by signs on $a$ and $e_3$.
Commutation with $X$ requires equal signs, while anticommutation
with $Y$ requires opposite signs. This proves $e=2$ and excludes
$\UO$. At size three $\mathcal J\subseteq\US$, so $u=\sqdepth$.
The two product rules now give $\VT$ and exclude $\VO$.
Thus $v=\sqdepth$ and the code is $\wcode{423S|S}$.

\paragraph{Exterior positions and completeness.}
Take the first four entries of the $s=0$ column with $j=0$
and add $\mathrm i I_3$ to each. The trace becomes nonreal,
and the transpose equations are unchanged. This realizes all four
exterior positions. The equality $\CC=\GG$ at size three precludes
any other exterior region. Of these four, three occurred at size two.
Thus $66+1=67$ full positions first appear at three, and the total
is $43+67=110$.

\paragraph{Sharpness of the third exclusion.}
For size four put
\[
 A=\begin{pmatrix}
 0&2&-2\mathrm i&-\mathrm i\\
 2&2&2&1\\
 \mathrm i&1&4&0\\
 2\mathrm i&2&0&4
 \end{pmatrix},\quad
 D=\diag(2,2,4,1),\quad
 M=I_2\oplus\begin{pmatrix}0&1\\1&0\end{pmatrix}.
\]
Here $DA=A^\dagger D$, $AM=MA^\dagger$ and $A\ne A^\dagger$,
giving $s=4,j=3$. But $\tr([X,Y]^3)=-768$ excludes $\EE$ in
any dimension, since a real invertible coefficient would take
$[X,Y]$ to its negative. To check the two symmetric arms, let $U$
diagonalize the leading real symmetric two-by-two block by unitary
similarity. Choose the phases of its columns so that
$U^\dagger(-\mathrm i,1)^{\mathsf T}$ is real. The upper-right block has columns $2(-\mathrm i,1)^{\mathsf T}$
and $(-\mathrm i,1)^{\mathsf T}$. The lower-left block has rows
$(\mathrm i,1)$ and $2(\mathrm i,1)$.
Hence $W=U\oplus I_2$ commutes with $M$ and makes $W^\dagger AW$
real. In that basis $I$ implements conjugation and $M$ implements
transposition. The corresponding symmetric unitary coefficients
are $WW^{\mathsf T}$ and $WMW^{\mathsf T}$. Neither orthogonal
arm is possible by $e=0$ and \eqref{eq:qd-vo-er}. Thus the code is
$\wcode{403S|S}$. At sizes one and two the pair $(s,e)=(4,0)$
is impossible by \cref{tab:gi-re-full}. This proves the minimum
four and \cref{sec:witness-extension-rule} gives all larger sizes.
\end{proof}

\begin{corollary}[Improved upper bounds in larger sizes]
\label{cor:three-better-bounds}
Imposing \eqref{eq:qd-vo-er} on the last column of
\cref{tab:refined-full-bounds} gives
\[
\begin{array}{c|ccccc}
 n&4&5&6\text{--}7&8\text{--}9&\geq10\\ \hline
 \text{Upper bound on }N_{21}(n)&192&197&251&466&587
\end{array}
\]
\end{corollary}
\begin{proof}
Delete each surviving word with $s=4,e=0$ and
$v\in\{\cirdepth,\bothdepth\}$. The $v=3$ case has already been
excluded by $\QD\cap\CSym=\RSym$. From four through seven this removes the
first two words of \eqref{eq:three-impossible}. At eight and nine
it also removes the words with $(j,u,v)=(0,0,\cirdepth)$,
$(1,1,\bothdepth)$ and $(1,\sqdepth,\cirdepth)$. From ten onward
$(1,1,\cirdepth)$ is removed as well. These are all the possibilities
by the two product rules and the pair minima. The decrease in the
eventual bound is therefore $6$, giving $593-6=587$.
\end{proof}

\paragraph{Independent three-dimensional membership check.}
The verification program reconstructs each matrix from the formulas
and computes all five coordinates. For the step distinguishing $e=1$
from $e=2$ it uses the following short test, which needs no proposed
parity. For $A=X+\mathrm iY\in\EE$ of size three,
\begin{equation}
 e=1\quad\Longleftrightarrow\quad
 \operatorname{disc}(\chi_X)<0,\quad Y\ne0,\quad
 XY+YX\in\R Y .
 \label{eq:three-real-depth}
\end{equation}
Indeed, if there is no real parity, \cref{prop:ER-normal-form}
requires a negative-square plane and a real line. On the plane
\eqref{eq:ER-negative-two} gives $X=aI+bJ_0$, $Y=cZ_0+dW_0$.
On the line $Y=0$. If $Y=0$ everywhere, $I$ is a parity.
If $b=0$, a reflection reversing the traceless symmetric plane
block of $Y$ gives a parity. Otherwise $X$ has a nonreal conjugate
pair and $XY+YX=2aY$. Conversely, if the three conditions hold,
$X$ has simple eigenvalues $\lambda,\lambda^*,r$ with
$\lambda\notin\R$, $r\in\R$. In its complex eigenbasis the relation
$XY+YX=tY$ with $t$ real implies
$(\lambda_i+\lambda_j-t)Y_{ij}=0$. This prevents mixing the real line
with the conjugate plane. Any real involution commuting with $X$
acts by one common sign on the conjugate pair and a sign on the
line. It therefore commutes with $Y$, so it cannot reverse $Y\ne0$.

The file \texttt{anc/\allowbreak size\_three\_catalogue.py}
compares these recomputed codes with \cref{tab:three-full-codes}
and the original $113$ candidates. Its companion
\texttt{anc/\allowbreak size\_three\_catalogue.csv} gives every decision and the
real and imaginary entries of each realized matrix.
\FloatBarrier

\subsection{Exact patterns at sizes four and five}
\label{sec:full-four-classification}
Of the $192$ candidates left by \cref{cor:three-better-bounds},
$110$ already occur at size three. The new question concerns the
other $82$. We give the decision table first, then prove three
restrictions and construct the surviving positions. Every exclusion
here is temporary. The thresholds will also determine the complete
count at size five.

\begin{theorem}[The size-four catalogue and its ten exclusions]
\label{thm:full-four-182}
Precisely the following ten interior positions fail at size four
among the $192$ candidates. The right column gives the first size
at which each position occurs.
\begin{equation}
\begin{array}{l|c}
 \text{Excluded full positions}&\text{Minimum size}\\ \hline
 \wcode{202S|S},\ \wcode{302S|S},\ \wcode{402S|S}&5\\
 \wcode{4030|-}&5\\
 \wcode{2020|-},\ \wcode{3020|-},\ \wcode{4020|-}&6\\
 \wcode{122B|B},\ \wcode{222B|B},\ \wcode{322B|B}&6
\end{array}
\label{eq:four-ten-exclusions}
\end{equation}
The counts inside $\GG$ are
\[
\begin{array}{c|rrrrrrr|r}
 s&0&1&2&3&4&5&6&\text{Total}\\\hline
 \text{Candidates}&64&31&31&31&24&2&1&184\\
 \text{Inherited}&28&20&20&20&15&2&1&106\\
 \text{First at four}&36&10&8&8&6&0&0&68\\ \hline
 \text{Realized}&64&30&28&28&21&2&1&174
\end{array}
\]
Both exterior regions $M_4(\C)\setminus\CC$ and $\CC\setminus\GG$
admit $v=\varnothing,\sqdepth,\bothdepth,3$. Hence
\[
 \boxed{N_{21}(4)=174+8=182.}
\]
Exactly $68+4=72$ positions are new at size four.
\end{theorem}

\begingroup\small
\renewcommand{\arraystretch}{1.06}
\begin{longtable}{@{\extracolsep{\fill}}cccccccr@{}}
\caption{All $174$ interior codes at size four. Fix the exact
$(e,j,u)$ on the left and read the possible $s$ in the column
for $v$. A dash means the cell is empty. No other choices occur.}
\label{tab:four-full-codes}\\
\toprule
$e$ & $j$ & $u$ & $\varnothing$ & $\sqdepth$ & $\bothdepth$ & $3$ & Count\\\midrule\endfirsthead
\multicolumn{8}{l}{\small Size four, continued. Cells list $s$ for each $v$.}\\
\toprule
$e$ & $j$ & $u$ & $\varnothing$ & $\sqdepth$ & $\bothdepth$ & $3$ & Count\\\midrule\endhead
\bottomrule\endfoot
$0$ & $0$ & $0$ & $0,1,2,3,4$ & $0,1,2,3,4$ & $0,1,2,3$ & $0,1,2,3$ & 18\\
$0$ & $0$ & $\sqdepth$ & $0,1,2,3,4$ & -- & -- & -- & 5\\
$0$ & $1$ & $0$ & $0,1,2,3,4$ & -- & -- & -- & 5\\
$0$ & $1$ & $1$ & -- & $0$ & $0$ & -- & 2\\
$0$ & $1$ & $\sqdepth$ & -- & $0,1,2,3,4$ & $0,1,2,3$ & -- & 9\\
$0$ & $2$ & $0$ & $0,1$ & -- & -- & -- & 2\\
$0$ & $2$ & $1$ & -- & $0$ & -- & -- & 1\\
$0$ & $2$ & $\sqdepth$ & -- & $0,1$ & -- & -- & 2\\
$0$ & $3$ & $0$ & $0,1,2,3$ & -- & -- & -- & 4\\
$0$ & $3$ & $1$ & -- & $0$ & -- & -- & 1\\
$0$ & $3$ & $\sqdepth$ & -- & $0,1,2,3,4,5$ & -- & -- & 6\\
\midrule
$1$ & $0$ & $0$ & $0$ & $0$ & $0$ & -- & 3\\
$1$ & $0$ & $\sqdepth$ & $0$ & -- & -- & -- & 1\\
$1$ & $1$ & $0$ & $0$ & -- & -- & -- & 1\\
$1$ & $1$ & $1$ & -- & $0$ & $0$ & -- & 2\\
$1$ & $1$ & $\bothdepth$ & -- & $0$ & -- & -- & 1\\
$1$ & $1$ & $\cirdepth$ & -- & $0$ & -- & -- & 1\\
$1$ & $1$ & $\sqdepth$ & -- & $0$ & $0$ & -- & 2\\
$1$ & $2$ & $0$ & $0$ & -- & -- & -- & 1\\
$1$ & $2$ & $1$ & -- & $0$ & -- & -- & 1\\
$1$ & $2$ & $\bothdepth$ & -- & -- & $0$ & -- & 1\\
$1$ & $2$ & $\cirdepth$ & -- & -- & $0$ & $0$ & 2\\
$1$ & $2$ & $\sqdepth$ & -- & $0$ & -- & -- & 1\\
$1$ & $3$ & $0$ & $0$ & -- & -- & -- & 1\\
$1$ & $3$ & $1$ & -- & $0$ & -- & -- & 1\\
$1$ & $3$ & $\bothdepth$ & -- & -- & $0$ & -- & 1\\
$1$ & $3$ & $\cirdepth$ & -- & -- & $0$ & -- & 1\\
$1$ & $3$ & $\sqdepth$ & -- & $0$ & -- & -- & 1\\
\midrule
$2$ & $0$ & $0$ & $0,1,2,3,4$ & $0,1,2,3,4$ & $0,1,2,3,4$ & -- & 15\\
$2$ & $0$ & $\sqdepth$ & $0,1,2,3,4$ & -- & -- & -- & 5\\
$2$ & $1$ & $0$ & $0,1,2,3,4$ & -- & -- & -- & 5\\
$2$ & $1$ & $1$ & -- & $0$ & $0$ & -- & 2\\
$2$ & $1$ & $\bothdepth$ & -- & $0,1,2,3$ & -- & -- & 4\\
$2$ & $1$ & $\cirdepth$ & -- & $0$ & -- & -- & 1\\
$2$ & $1$ & $\sqdepth$ & -- & $0,1,2,3,4$ & $0,1,2,3,4$ & -- & 10\\
$2$ & $2$ & $0$ & $0,1,2,3,4$ & -- & -- & -- & 5\\
$2$ & $2$ & $1$ & -- & $0$ & -- & -- & 1\\
$2$ & $2$ & $\bothdepth$ & -- & -- & $0$ & -- & 1\\
$2$ & $2$ & $\cirdepth$ & -- & -- & $0$ & -- & 1\\
$2$ & $2$ & $\sqdepth$ & -- & $0,1,2,3,4$ & -- & -- & 5\\
$2$ & $3$ & $0$ & $0,1,2,3,4$ & -- & -- & -- & 5\\
$2$ & $3$ & $1$ & -- & $0$ & -- & -- & 1\\
$2$ & $3$ & $\bothdepth$ & -- & -- & $0,1,2,3$ & -- & 4\\
$2$ & $3$ & $\cirdepth$ & -- & -- & $0$ & -- & 1\\
$2$ & $3$ & $\sqdepth$ & -- & $0,1,2,3,4$ & -- & -- & 5\\
\midrule
$3$ & $0$ & $\bothdepth$ & $0,1,2,3,4$ & -- & -- & -- & 5\\
$3$ & $1$ & $\bothdepth$ & -- & $0,1,2,3,4$ & -- & -- & 5\\
$3$ & $2$ & $\bothdepth$ & -- & -- & $0,1,2,3,4$ & -- & 5\\
$3$ & $3$ & $\bothdepth$ & -- & -- & $0,1,2,3,4,5$ & $0,1,2,3,6$ & 11\\
\midrule
\multicolumn{7}{r}{Total inside $\GG$}&174\\
\end{longtable}
\endgroup

\paragraph{Proof strategy for \cref{thm:full-four-182}.}
Adjoin the scalar $1000$ to each of the $110$ representatives of
\cref{thm:full-three-110}. Direct substitution into the characteristic
polynomials verifies spectral separation. Hence
\cref{sec:witness-extension-rule} preserves every test.
To see exactly what remains, subtract these positions from the
candidate list obtained from the ten pair tables and
\cref{cor:three-better-bounds}. Partition the $78$ remaining interior
candidates by the following disjoint conditions.
\[
\begin{array}{l|rrr}
 &\text{Candidates}&\text{Excluded}&\text{Realized}\\ \hline
 j=2,\ e\in\{0,2\},\ u\in\{0,\sqdepth\} &20&6&14\\
 e=2,\ j\in\{1,2\},\ u=\bothdepth &8&3&5\\
 u=1 &12&0&12\\
 \text{Remaining interior positions}&38&1&37\\\hline
 \text{Total}&78&10&68
\end{array}
\]
Four further candidates lie in $\CC\setminus\GG$. We treat the
first row separately because it gives a parity theorem independent
of the enumeration.

\paragraph{The nonsymmetric orthogonal adjoint sector.}
The case $j=2$ has an extra restriction in dimension four. Its proof
uses the Gram matrix of a Jordan basis and works even when nonzero real
eigenvalues have chains of length two.

\begin{proposition}[Real parity from a skew adjoint coefficient in size four]
\label{prop:four-jo-nzero}
Suppose $A\in\RR$ has size four and every Jordan block has size at most
two. If $AO=OA^\dagger$ for a real skew-symmetric orthogonal $O$, then
$A\in\PP$. The same conclusion holds for every such $A$ in
$\JO\setminus\JS$. In particular,
\[
  \Nzero\cap(\JO\setminus\JS)\subseteq\PP\qquad(n=4).
\]
\end{proposition}
\begin{proof}
\emph{Reduction to the skew case.}
Take an orthogonal coefficient $O$ for a matrix in $\JO\setminus\JS$.
The symmetric part of $O$ is also an adjoint coefficient. If it were
invertible, its orthogonal polar factor would give a symmetric
orthogonal coefficient by \cref{thm:matched-polar}. Hence
$\ker(O^2+I)$ is nonzero. This real subspace has even dimension and
reduces $A$ after complexification, since $A$ commutes with the normal
matrix $O^2$. If its dimension is two, both two-dimensional blocks
belong to $\RR\cap\JO$ and admit real parities by
\eqref{eq:intersections-two-JO-in-P}. Their direct sum suffices.
Otherwise $O^2=-I$, so $O^{\mathsf T}=-O$.

\emph{A real Gram matrix.}
For any such skew $O$, the matrix $M=\mathrm i O$ is a Hermitian
involution of inertia $(2,2)$ and $A^\dagger M=MA$. Write
$[x,y]=x^\dagger My$. The real primary components are mutually
orthogonal for this form. Indeed, $(A-\lambda I)^2$ annihilates the
$\lambda$-component and is invertible on every other primary component,
so moving this factor between the two arguments gives zero.
Consequently each restriction of the form is nondegenerate. On one
component put $D=A-\lambda I$, where $D^2=0$. If $D\ne0$, the
nonzero Hermitian form $[x,Dy]$ admits a vector $y$ with
$[y,Dy]\ne0$. Rescale it so that $[y,Dy]=\varepsilon=\pm1$.
For $x=Dy$ we have $[x,x]=0$. Replacing $y$ by
$y-[y,y]x/(2\varepsilon)$ gives a Jordan chain $(x,y)$ with Gram
matrix $\varepsilon F$, where
\[
  F=\begin{pmatrix}0&1\\1&0\end{pmatrix},
  \qquad Z=\diag(1,-1).
\]
Split off the orthogonal complement, which is $D$-invariant, and
repeat. The remaining eigenvectors can be chosen with diagonal Gram
entries $\pm1$. Thus $A=W N W^{-1}$ with $N$ in real Jordan form and,
after reordering blocks and possibly negating $M$,
\[
   G=W^\dagger M W\in
   \{Z\oplus Z,\ F\oplus Z,\ F\oplus\sigma F\},\qquad \sigma=\pm1.
\]
These possibilities correspond to zero, one and two chains of length
two. In each case $G^2=I$ and $\det G=1$.

\emph{The skew matrix and the parity equation.}
Set $C=W^{-1}W^*$ and $Y=GC=W^\dagger M W^*$. Then
$CC^*=I$, $Y^{\mathsf T}=-Y$ and $Y^*=GY^{-1}G$.
Since $|\det Y|=1$, its Pfaffian has modulus one. Multiplying $W$ by
a common phase $z$ multiplies $Y$ by $z^{-2}$ and the Pfaffian by
$z^{-4}$. Normalize $\operatorname{pf}(Y)=1$. Write the upper entries
in order $(12,13,14,23,24,34)$ as $(a,b,c,d,h,f)$. Then
$af-bh+cd=1$, and the upper entries of $Y^{-1}$ are
$(-f,h,-d,-c,b,-a)$. We obtain
\[
\begin{array}{c|rrrrrr}
 G & a^*& b^*&c^*&d^*&h^*&f^*\\ \hline
 Z\oplus Z       & f& h& d& c& b& a\\
 F\oplus Z       & f&-c&-b& h& d& a\\
 F\oplus\sigma F & f&\sigma b&-\sigma c&-\sigma d&\sigma h&a
\end{array}
\]
It suffices to find $B$ satisfying
\begin{equation}
 BN=NB,\quad B^{\mathsf T}G=GB,\quad BB^*=I,\quad
 Y=B^{\mathsf T}Y^* B .
 \label{eq:four-jo-phase}
\end{equation}
Indeed the last equation gives $C=BC^*B$, hence $CB^*=BC^*$.
Therefore $\mathcal P=W B(W^*)^{-1}$ satisfies
$\mathcal P=\mathcal P^*$, $\mathcal P\mathcal P^*=I$ and
$A\mathcal P=\mathcal P A^*$. This is the desired real involution.

\emph{Solving the phase equations.}
Put $\rho(x)=x/x^*$ for $x\ne0$ and $\rho(0)=1$. For real $r$ set
\[
 D(r)=\begin{pmatrix}1&\mathrm i r\\0&1\end{pmatrix}.
\]
On a length-two chain every phase multiple of $D(r)$ satisfies the
first three equations of \eqref{eq:four-jo-phase}. On an eigenline
any phase works. We verify the last equation in each case.

\begin{enumerate}[label=(\roman*)]
\item For $G=Z\oplus Z$, take $B=\diag(p_1,p_2,p_3,p_4)$ with
\[
 p_1^2=\rho(a)\rho(b)\rho(c),\qquad
 (p_2,p_3,p_4)=p_1^{-1}(\rho(a),\rho(b),\rho(c)).
\]
The first three upper entries now agree. The product of the four
phases is one, so the three opposite entries agree by the first
row of the table.

\item For $G=F\oplus Z$, take $B=qD(r)\oplus s\oplus t$ with
$q^2=\rho(a)$ and $st=q^{-2}$. This gives the required entries $a,f$.
The remaining equations are
\[
 \begin{aligned}
 b&=qs b^*, &c&=qt c^*,\\
 d&=qs(d^*+\mathrm i r b^*), &h&=qt(h^*+\mathrm i r c^*).
 \end{aligned}
\]
If $b\ne0$, take $qs=\rho(b)$, $qt=\rho(c)$ and
$r=2\operatorname{Im}(d/b)$. Indeed $c=-b^*$, $h=d^*$ and
$h/c=-(d/b)^*$, so the two ratios have the same imaginary part.
If $b=0$ then $c=0$. Take $r=0$, $qs=\rho(d)$ and $qt=\rho(d)^{-1}$.

\item For $G=F\oplus\sigma F$, take $B=qD(r)\oplus sD(t)$ with
$q^2=\rho(a)$ and $qs=\pm\sigma$. Again $a,f$ agree. We need
\[
 \begin{aligned}
 b&=qs b^*, & c&=qs(c^*+\mathrm i t b^*),\\
 d&=qs(d^*+\mathrm i r b^*), &
 h&=qs(h^*+\mathrm i r c^*+\mathrm i t d^*-rt b^*).
 \end{aligned}
\]
For $b\ne0$, choose $qs=\sigma$,
$t=2\operatorname{Im}(c/b)$ and $r=2\operatorname{Im}(d/b)$.
Both ratios are purely imaginary. Thus $c^*/b^*=-\mathrm i t/2$
and $d^*/b^*=-\mathrm i r/2$, so the three correction terms in
the last equation sum to zero. For $b=0$ and $(c,d)\ne(0,0)$,
choose $qs=-\sigma$. The only remaining condition is
$2h=\mathrm i r c+\mathrm i t d$. It is solvable over $\R$ because
$h,\mathrm i c,\mathrm i d$ lie on the same real line in $\C$ by
the last row of the table. For $b=c=d=0$, take $qs=\sigma$ and
$r=t=0$.
\end{enumerate}
This proves both assertions. The specialization to $\Nzero$ follows
from \cref{prop:Nzero-jordan}.
\end{proof}

\paragraph{A lower bound in dimension five.}
The six positions with $s\in\{2,3,4\}$, $e=0$, $j=2$ and
$(u,v)\in\{(0,\varnothing),(\sqdepth,\sqdepth)\}$ are therefore
impossible in size four. For $u=0$ they remain impossible in size
five. Indeed, the same decomposition by $\ker(O^2+I)$ gives either
$4+1$ or $2+3$. In the first case the four-dimensional block has a
skew orthogonal coefficient, so \cref{prop:four-jo-nzero} gives a real
parity. The remaining real scalar has parity $1$, forcing $e\geq2$.
In the second case both blocks lie in $\US$ by \cref{prop:UA-position},
so their direct sum also lies in $\US$, forcing $u\ne0$.
Together with \cref{prop:gi-ej-full} for smaller sizes this gives the
lower bound six for all three positions with $u=0$.

\paragraph{Fourteen representatives in size four.}
For $j=2$, $e\in\{0,2\}$ and
$(u,v)\in\{(0,\varnothing),(\sqdepth,\sqdepth)\}$ all the remaining
positions occur. Write
\[
 E=I_2,\qquad F=\begin{pmatrix}0&1\\1&0\end{pmatrix},\qquad
 J_0=\begin{pmatrix}0&1\\-1&0\end{pmatrix},\qquad
 \Omega=\begin{pmatrix}0&E\\-E&0\end{pmatrix}.
\]
Each representative satisfies $A\Omega=\Omega A^\dagger$. We specify
$s,e$ and the choice of $u$ first, then verify the exact adjoint and
diamond positions together.

\begin{enumerate}[label=(\roman*)]
\item \emph{Four representatives with $e=0$.}
For $a,b\in\{0,1\}$ put
\[
 R_a=\begin{pmatrix}\mathrm i a&1+\mathrm i(1-a)\\0&0\end{pmatrix},
 \qquad
 A_{ab}=\begin{pmatrix}R_a&bJ_0+\diag(0,\mathrm i)\\0&R_a^\dagger\end{pmatrix}.
\]
Here $s=1-a$ and $u=\sqdepth$ precisely for $a=b$, with $u=0$
otherwise. Indeed $\chi_{A_{ab}}(x)=x^2(x^2+a)$ and the rank is
three. At $a=0$ the sole nilpotent block has size four. For the real
solutions of $A_{ab}S=SA_{ab}^*$, elimination gives
\[
 \begin{cases}
 \operatorname{span}_{\R}\{E_{13}\},&a=1,\\
 \operatorname{span}_{\R}\{E_{13},E_{14}+E_{23}\},&a=0 .
 \end{cases}
\]
Every solution is singular.

\item \emph{Eight representatives with $e=2$ and $s\leq3$.}
For $d\in\{1,0,-1\}$ put
\[
 N_d=\mathrm i\begin{pmatrix}0&\diag(1,2)\\\diag(d,-1)&0\end{pmatrix},
 \quad T_Q=\begin{pmatrix}E&Q\\0&E\end{pmatrix},\quad
 A_{d,Q}=T_Q N_d T_Q^{-1}.
\]
Use $Q=E+F$ for $u=0$ and $Q=F+\mathrm iJ_0$ for $u=\sqdepth$.
The real parity in both families is
\[
 \mathcal P=\begin{pmatrix}-E&2\operatorname{Re} Q\\0&E\end{pmatrix}.
\]
The characteristic polynomial is $(x^2+d)(x^2-2)$. At $d=1$ this
gives $s=0$. At $d=0$ the rank is three, so the double zero has a
single chain and $s=2$. Include also $A_{0,Q}+I_4$, moving the
defective eigenvalue to one and giving $s=1$. At $d=-1$ the four
roots are real and simple. A positive diagonal metric is impossible
for $Q=E+F$ because the first diagonal entry is $-\mathrm i$.
For $Q=F+\mathrm iJ_0$ the product of entries $(1,2)$ and $(2,1)$
is $-2$, which also precludes such a metric. Hence $s=3$.

\item \emph{Two representatives with $e=2$ and $s=4$.}
Put
\[
 H=\begin{pmatrix}F&J_0+\mathrm iF\\-J_0-\mathrm iF&F\end{pmatrix},
 \quad L_r=\diag(1,2,2r,r),\quad A_r=L_r^{-1}H L_r,\qquad r=2,3 .
\]
Here $u=\sqdepth$ for $r=2$ and $u=0$ for $r=3$.
The matrix $H$ is Hermitian, $L_r^2$ is a positive diagonal metric,
and $A_r\ne A_r^\dagger$. A real parity is
$\mathcal P=\begin{psmallmatrix}0&rF\\F/r&0\end{psmallmatrix}$.
\end{enumerate}

\emph{Common certificates.}
Stack the rows of an unknown intertwiner into a column. Define
\[
 K(A,B)=A\otimes I_4-I_4\otimes B^{\mathsf T},\qquad
 L(A,B)=\begin{pmatrix}K(A,B)\\ K(A^\dagger,B^\dagger)\end{pmatrix},
 \qquad
 R(D)=\begin{pmatrix}\operatorname{Re} D\\\operatorname{Im} D\end{pmatrix}.
\]
Thus $L$ imposes both matched equations and $R$ restricts the unknown
to real entries. Exact row reduction for each choice above gives
\[
\begin{array}{c|ccc}
 u & \rank_{\R} R(L(A,A^\dagger)) & \rank_{\R} R(L(A,A^*))
       & \rank_{\C} L(A,A^*)\\ \hline
 0&15&16&16\\
 \sqdepth&15&16&15
\end{array}
\]
The first real kernel is spanned by $\Omega$, proving $j=2$.
The second is zero, excluding $\UO$ and hence $\PTO$. This makes
$e=2$ exact whenever a parity was exhibited. In the last column
rank sixteen excludes $\UA$. At rank fifteen explicit symmetric
unitary coefficients for $A U=UA^*$ are
\[
 \begin{aligned}
 U_{00}&=\diag(-\mathrm i,-1,\mathrm i,1),&
 U_{11}&=\frac15
 \begin{pmatrix}
 1&-4\mathrm i&2&2\mathrm i\\
 -4\mathrm i&-1&2\mathrm i&-2\\
 2&2\mathrm i&-1&4\mathrm i\\
 2\mathrm i&-2&4\mathrm i&1
 \end{pmatrix},\\
 U_{d,F+\mathrm iJ_0}&=\diag(\mathrm i,-1,-\mathrm i,1),&
 U_{r=2}&=\frac1{\sqrt5}
 \begin{pmatrix}
 1+2\mathrm i&0&0&0\\
 0&-1&0&2\\
 0&0&-1-2\mathrm i&0\\
 0&2&0&1
 \end{pmatrix}.
 \end{aligned}
\]
The same coefficient works after the real shift. Finally
\eqref{eq:UA-J-UET-intersection} and \cref{prop:diamond-V} give
$A\in\VS$ exactly when $A\in\UA$ here. Membership in $\VO$ would
combine with $\Omega$ to give a real orthogonal conjugation
coefficient, which has already been excluded. Thus the transpose
coordinate is $\sqdepth$ or $\varnothing$ as asserted.
The exact rank calculations and the Pfaffian identities can be
reproduced with \texttt{anc/\allowbreak four\_jo.py}.

\begin{proof}[Completion of the proof of \cref{thm:full-four-182}]
\Cref{prop:four-jo-nzero} and its accompanying constructions settle
the first row. We now settle the second and third rows, then prove
the remaining obstruction and give the other witnesses.

\paragraph{Orthogonal conjugation with real, nonorthogonal parity.}
\label{sec:four-overlap-real}
Consider $e=2$, $u=\bothdepth$ and $j=1,2$ with $0\leq s\leq3$.
At size four all four $j=1$ positions occur, whereas $j=2$ is
possible only for $s=0$. Through size five we have
\begin{equation}
 \RR\cap\UO\cap(\JO\setminus\JS)\ \subseteq\ \PTO
 \qquad(n\leq5).
 \label{eq:four-overlap-real}
\end{equation}

\emph{Reduction to two skew coefficients.}
Normalize the real orthogonal conjugation coefficient as in
\eqref{eq:JO-normalized-count-types}. The involutory summand
already gives orthogonal parity. On a skew plane the matrix is
a real scalar, by real spectrum and \eqref{eq:ER-negative-two}.
The only remaining possibility is a skew four-dimensional summand
with coefficient $\Omega$, possibly accompanied by a real scalar
line. On deleting that line the four-dimensional matrix still
belongs to $\JO$. Indeed, add $t(0_4\oplus1)$ to a real orthogonal
adjoint coefficient. For all but finitely many real $t$ both the
whole coefficient and its last entry are invertible. The Schur
complement satisfies both matched equations by the calculation
in \cref{prop:diamond-pairing}, and \cref{thm:matched-polar}
gives the real orthogonal factor. This argument allows coincident
eigenvalues. A symmetric orthogonal adjoint coefficient on the
four-dimensional block would extend by $1$ to the whole matrix.

Normalize the adjoint coefficient $O$ on this block in turn.
A purely involutory $O$ is therefore excluded. If $O$ has a
single skew plane, its matrix on that plane is
$\alpha I_2+\mathrm i(bZ+mF+kJ_0)$ by
\eqref{eq:JO-quarter-two-form}. Here
$Z=\diag(1,-1)$, $F=\left(\begin{smallmatrix}0&1\\1&0\end{smallmatrix}\right)$
and $J_0=ZF$. The reflection $(mZ-bF)/\sqrt{m^2+b^2}$, or $Z$
when $b=m=0$, gives orthogonal parity there. The complementary
plane inherits $\UO$ by the same Schur complement argument, now
adding $t$ times this reflection on the first plane to the
conjugation coefficient. In size two real spectrum and $\UO$
give $\PTO$ by the preceding normalization. Combining the two
parities proves the assertion in this case.

\emph{The two skew coefficients in dimension four.}
We are left with $\Omega^2=O^2=-I_4$. The symmetry $\Omega K$
pairs the Jordan blocks of each size at each real eigenvalue
by \cref{prop:negative-square-converse}. Thus there are either
two distinct real eigenvalues, each semisimple of multiplicity
two, or one eigenvalue with blocks of size at most two.
Subtracting the real mean eigenvalue preserves all witness
equations. Denote the centered matrix by $A=X+\mathrm iY$, so
\[
 \tr A=0,\qquad A^2=\delta I_4,\qquad \delta\geq0.
\]
For a real orthogonal calculation introduce
\[
 \begin{array}{lll}
 L_1=J_0\otimes I_2,&L_2=Z\otimes J_0,&L_3=L_1L_2,\\
 R_1=I_2\otimes J_0,&R_2=J_0\otimes Z,&R_3=R_1R_2 .
 \end{array}
\]
Write $L(a)=\sum a_iL_i$ and similarly $R(a)$. The two triples
commute with each other and each satisfies the quaternion identities,
for example $R(a)R(b)=-(a\cdot b)I_4+R(a\times b)$.
The six skew matrices form a basis of the skew space, and
$I_4,L_iR_j$ form a basis of the symmetric space, as is seen
by trace orthogonality. A skew matrix $L(a)+R(b)$ squaring to
$-I_4$ lies in just one triple, since the mixed term
$2L(a)R(b)$ must vanish. Interchanging the tensor factors exchanges
the triples. Conjugation by $\exp(\theta L_i/2)$ rotates the
$L$ axes about the $i$th axis and fixes the $R$ axes, and
conversely. Thus we may take $\Omega=L_1$.

Commutation of $X$ and anticommutation of $Y$ with $L_1$ now give
\[
 X=\ell L_1+R(x)+L_1R(y),\qquad
 Y=u_0L_2+v_0L_3+L_2R(z)+L_3R(w).
\]
The equations $XO=OX^{\mathsf T}$ and $YO=-OY^{\mathsf T}$
separate into symmetric and skew parts. For $X$ the symmetric
part commutes with $O$ and the skew part anticommutes, with
the roles reversed for $Y$.

If $O=L(t)$, then $x=0$, $\ell t_1=0$, and $y=0$ unless
$t$ is parallel to the first axis. Also $(0,u_0,v_0)$ is
parallel to $t$ and $t_2z+t_3w=0$. For $t$ along the first
axis $A$ is complex symmetric. Since $\UO\subseteq\EE$,
\cref{cor:ER-real-collapse,lem:polar-parity} give orthogonal
parity. Otherwise rotate about the first axis to put $t_3=0$,
$t_2\ne0$. This leaves
$X=\ell L_1$ and $Y=u_0L_2+L_3R(w)$. Then
$\mathcal P=L_1R(h)$, with $h$ a unit vector parallel to $w$
or arbitrary for $w=0$, commutes with $X$ and anticommutes
with $Y$. It is symmetric orthogonal.

If $O$ lies in the other triple, take $O=R_1$. The adjoint
equations force $\ell=0$, $x,z,w$ perpendicular to the first
axis, and $y$ parallel to it. Rotations about the two first
axes independently align $R(x)$ with $R_2$ and the skew part
of $Y$ with $L_2$. Thus
\[
 X=pR_2+cL_1R_1,\qquad
 Y=u_0L_2+L_2(aR_2+bR_3)+L_3(dR_2+fR_3).
\]
Here $X^2=(c^2-p^2)I_4$. Expanding $(XY+YX)/2=0$ gives
\[
 -paL_2-pdL_3+(cf+pu_0)L_2R_2-cdL_2R_3
             -cbL_3R_2+caL_3R_3=0.
\]
For $c\ne0$ we obtain $a=b=d=0$, and $\mathcal P=L_3R_2$
works. For $c=0$, $p\ne0$ we get $a=d=u_0=0$. Then $Y$ is
symmetric and $X^2-Y^2$ is negative definite, contradicting
$\delta\geq0$. Finally if $c=p=0$, then $Y^2=-\delta I_4$.
For $u_0=0$ symmetry gives $Y=0$. Otherwise the $R_2,R_3$
coefficients of $Y^2$ give $-2u_0a=-2u_0b=0$. This again
leaves $Y=u_0L_2+L_3R(w)$, for which the parity above works.
This proves \eqref{eq:four-overlap-real}.

\emph{Sharpness.}
The three excluded positions
$\wcode{122B|B},\wcode{222B|B},\wcode{322B|B}$ first occur
in size six. Take the respective four-dimensional representatives
$\wmat{123B|B},\wmat{223B|B},\wmat{323B|B}$ of
\cref{prop:gi-rub} and adjoin $10I_2+\wmat{432B|B}$ using the
\hyperref[ex:aux-L2]{two-dimensional adjoint example}. The second
spectrum $10\pm\sqrt2$ is disjoint from the first, so each intertwining
equation splits over the two summands. The first retains $s$
and $e=2$, the second enforces $j=2$, and both have the two
double frames. Explicitly, real parities on these sums are
\[
 \frac1{\sqrt{2x-1}}\begin{pmatrix}-J_0&2I_2\\xI_2&J_0\end{pmatrix}
 \oplus Z,\qquad x=1,1,2
\]
in the displayed order. The square of the unscaled first block
is $(2x-1)I_4$, and substitution in the formula for $A_d$ of
\cref{prop:gi-rub} gives the conjugation equation for $d=x/2$.

\emph{Five witnesses at size four.}
For $a=1,2,3$ take
\[
 A_a=\begin{pmatrix}
 2&\mathrm i(a+2)&-1+\mathrm i&-1-\mathrm i\\
 \mathrm i(a-2)&-2&-1-\mathrm i&-1+\mathrm i\\
 1+\mathrm i&1-\mathrm i&2&-\mathrm i(a+2)\\
 1-\mathrm i&1+\mathrm i&-\mathrm i(a-2)&-2
 \end{pmatrix},\quad
 B=\begin{pmatrix}
 0&-\mathrm i&1-\mathrm i&0\\
 -3\mathrm i&0&0&-1+\mathrm i\\
 -1-\mathrm i&0&0&\mathrm i\\
 0&1+\mathrm i&3\mathrm i&0
 \end{pmatrix}.
\]
Their positions in order are
\[
 \begin{array}{c|ccccc}
 W&A_3&I_4+A_2&A_2&A_1&B\\ \hline
 \text{Code}&\wcode{021B|S}&\wcode{121B|S}&\wcode{221B|S}&
 \wcode{321B|S}&\wcode{022B|B}
 \end{array}
\]
Indeed $A_a^2=(4-a^2)I_4$. The nonzero square-zero case
has a defective eigenvalue at zero, moved to one by the shift.
For $a=1$ the distinct roots of the annihilating polynomial
give diagonalizability, while $(A_1)_{13}(A_1)_{31}=-2$ excludes
a positive diagonal metric. The characteristic polynomial
of $B$ is $\lambda^4+10\lambda^2+1$.

Direct multiplication gives the two conjugation coefficients
$\diag(-\mathrm i,\mathrm i,1,-1)$ and $J_0\otimes I_2$
for every $W$. Real involutory parities for the $A_a$ and $B$
respectively are
\[
 \frac1{\sqrt3}\begin{pmatrix}
 2&0&0&-1\\0&-2&-1&0\\0&1&2&0\\1&0&0&-2
 \end{pmatrix},\qquad
 \frac1{\sqrt3}\begin{pmatrix}
 0&0&0&1\\0&0&3&0\\0&1&0&0\\3&0&0&0
 \end{pmatrix}.
\]
Also $BO=OB^\dagger$ for $O=I_2\otimes J_0$.
By \cref{prop:diamond-pairing} each $W$ is unitarily similar
to $D\oplus D^*$ with $D$ of size two. Both summands are in
$\VS$, hence so is $W$. The product rules of
\cref{sec:intertwiner-comparison} give $W\in\mathcal J$ and
$W\in\VO\iff W\in\JO$. In particular $B\in\VO\setminus\CSym$.

For the negative tests write $W=X+\mathrm iY$ and form the
coefficient matrices for the real linear maps
\[
 \begin{aligned}
 C(T)&=(XT-TX,\ YT+TY),\\
 D(T)&=(XT-TX^{\mathsf T},\ YT+TY^{\mathsf T},
        \ X^{\mathsf T}T-TX,\ Y^{\mathsf T}T+TY).
 \end{aligned}
\]
Use symmetric $T$ for $C$ throughout and for $D$ at $B$,
with basis $E_{ii}, E_{ij}+E_{ji}$ for $i<j$. For $D$ at
$A_a$ use all $E_{ij}$. Stacking all output entries and reducing the Gram determinants
modulo $101$ gives
\[
 \begin{array}{c|rrrr}
 &A_1&A_2&A_3&B\\ \hline
 \det(C^{\mathsf T}C)&80&46&65&86\\
 \det(D^{\mathsf T}D)&93&78&99&85
 \end{array}
\]
The first row excludes $\PTO$. The second uses the matched
adjoint equations and excludes $\JO$ for all $A_a$ and $\JS$
for $B$. The real shift leaves the two maps unchanged.

\paragraph{The twelve positions with \texorpdfstring{$u=1$}{u=1}.}
All twelve candidates are attained. We use $E=I_2$,
$J=J_0=\left(\begin{smallmatrix}0&1\\-1&0\end{smallmatrix}\right)$,
$F=\left(\begin{smallmatrix}0&1\\1&0\end{smallmatrix}\right)$ and
$Z=\diag(1,-1)$. In the following constructions the real coefficient
space for conjugation is either zero or one-dimensional. To certify
its dimension, write $A=X+\mathrm iY$ with $X,Y$ real and set
\[
 \mathcal L(A)=\begin{pmatrix}
 X\otimes I_4-I_4\otimes X^{\mathsf T}\\
 Y\otimes I_4+I_4\otimes Y^{\mathsf T}
 \end{pmatrix}.
\]
Its real kernel consists of the entries of $S$ in row order with
$AS=SA^*$. Row and column indices below start at one.

\emph{The six positions with $j=1$.}
Take $A_\epsilon$ of \eqref{eq:eu-twists} and set
$z=(3+4\mathrm i)/5$, $C_{k,\epsilon}=D_k A_\epsilon D_k^\dagger$,
where the diagonal matrices $D_k$ and the resulting codes are
\[
\begin{array}{c|c|cc}
 k&\text{Diagonal of }D_k&\epsilon=1&\epsilon=-1\\ \hline
 0&(z,1,1,1)&\wcode{0011|S}&\text{unused}\\
 1&(z,z^*,1,1)&\wcode{0011|B}&\text{unused}\\
 2&(z,1,1,z^*)&\wcode{0111|S}&\wcode{0211|S}\\
 3&(z,z^*,z,z^*)&\wcode{0111|B}&\wcode{0211|B}
\end{array}
\]
Indeed $\tr(C_{k,\epsilon}^2)=-4$, giving $s=0$. By the proof of
\eqref{eq:eu-twists} the unitary coefficients for conjugation,
adjoint and transpose are unique up to phase and may be taken as
\[
 D_k(J\otimes E)D_k^{\mathsf T},\qquad
 D_k(F\otimes F)D_k^\dagger,\qquad
 D_k(Z\otimes F)D_k^{\mathsf T}.
\]
The first is skew-symmetric. Neither of the first two is real up to
phase, since two of its nonzero entries have a ratio equal up to sign
to $z,z^2$ or $z^4$, or their reciprocals. The last is symmetric and
real up to phase exactly for $k=1,3$. All six matrices have
$A^{\mathsf T}\ne A$, since entries $12,21$ have unequal absolute
values. This gives the displayed $j,u,v$.

For $k=0,1$, use rows $1$ through $12$ and $17$ through $20$ of
$\mathcal L(C_{k,1})$ and all columns. Their determinants modulo
$11$ are $1,6$, respectively. Hence $e=0$. For $k=2,3$ delete
row $19$ and column $13$ from this choice. The determinants modulo
$11$, in the order $(2,+),(2,-),(3,+),(3,-)$, are $1,2,2,7$.
These computations use rational entries with denominators prime to
$11$. A nonzero real solution is $S=J\otimes T_\epsilon$ since
$D_kSD_k^{\mathsf T}=S$ in these last two rows. Thus the kernel is
precisely $\R S$. The identity $S^2=-\epsilon I_4$ gives $e=1,2$
for $\epsilon=1,-1$, respectively.

\emph{The six positions with $j=2,3$.}
For $t\in\{1/2,1/4,1\}$ put $q_2=1+\mathrm it$,
$q_3=t+\mathrm i/2$, and set
\[
 W_2(t)=\begin{pmatrix}
 \mathrm i(2F+Z)&q_2E\\ q_2^*E&\mathrm i(F-Z)
 \end{pmatrix},\qquad
 W_3(t)=\begin{pmatrix}
 J+\mathrm iF&\mathrm i q_3 Z\\
 -\mathrm i q_3^*Z&J
 \end{pmatrix}.
\]
The parameter changes the real conjugation test while preserving
the other four coordinates.
\[
\begin{array}{c|ccc}
 t&1/2&1/4&1\\ \hline
 W_2(t)&\wcode{0021|S}&\wcode{0121|S}&\wcode{0221|S}\\
 W_3(t)&\wcode{0031|S}&\wcode{0131|S}&\wcode{0231|S}
\end{array}
\]
In fact the traces of the squares $\tr(W_j(t)^2)$ are $4t^2-10$ and
$4t^2-5$, respectively, both negative at the indicated values.
For either $j$ the skew-symmetric unitary coefficient
\[
 U_j=|q_j|^{-1}\diag(q_j J,q_j^* J)
\]
satisfies $W_j(t)U_j=U_j W_j(t)^*$ by multiplication. It is not
real up to phase. Real orthogonal adjoint coefficients are
$O_2=\diag(J,J)$ and $O_3=\diag(Z,Z)$.

To see uniqueness up to phase, any commuting unitary commutes
with the Hermitian and skew-Hermitian parts. The square of the
latter is $\diag(-5E,-2E)$ for $W_2$ and $\diag(-2E,-E)$ for
$W_3$. Hence the unitary is $\diag(R_1,R_2)$. The upper right
block gives $R_2=R_1$ for $W_2$ and $R_2=ZR_1Z$ for $W_3$.
In the first case $R_1$ commutes with $2F+Z,F-Z$, in the second
with $J+\mathrm iF,-J$. Each pair has scalar commutant. The
quotient of any two unitary solutions to the same intertwining
equation must therefore be scalar. This proves $u=1$ and
excludes $\JS$ in the skew case $j=2$. Both matrices lie in
$\VT=\VS$ by the unitary product rule at this size. Membership
in $\VO$ would imply $\UO$ since $\JO$ holds. Thus $v=\sqdepth$.

Finally the following real conjugation coefficients satisfy
$W_j(t)S_j=S_j W_j(t)^*$ and $S_j^2=(4t^2-1)I_4$.
\[
 S_2=\begin{pmatrix}-J&-2tZ\\-2tZ&-J\end{pmatrix},
 \qquad S_3=\begin{pmatrix}J&2tE\\2tE&-J\end{pmatrix}.
\]
Take all columns except $15$ and rows $1$ through $8$, $17$
through $20$, $23,24,28-j$ of $\mathcal L(W_j(t))$. The two
determinants are
\[
 -216t,\qquad -\frac{(2t+1)(2t^2-1)}{64},
\]
respectively, nonzero at the three specified values. Each kernel
is therefore exactly $\R S_j$. At $t=1/2$ the line consists of
singular matrices. At $t=1/4$ every nonzero member has negative
scalar square, and at $t=1$ rescaling gives a real involution.
This gives the asserted $e=0,1,2$. The minors and all twelve
positions are checked in \texttt{anc/\allowbreak four\_gap.py}.

\paragraph{The remaining exclusion with a diagonal metric.}
We claim that in size four
\begin{equation}
 (\QD\setminus\HH)\cap\JS\ \subseteq\ \PP\cup\US .
 \label{eq:four-diagonal-JS}
\end{equation}
This excludes exactly $\wcode{4030|-}$ among the remaining candidates.
As in \cref{prop:three-diagonal-obstructions}, take $D=L^2>0$
diagonal, $H=LAL^{-1}$ Hermitian, $M$ a real symmetric orthogonal
adjoint coefficient and $C=L^{-1}ML^{-1}$. Then $HC=CH$.
If all eigenspaces of $C$ have dimension at most two, the
blockwise parity construction there gives $A\in\PP$. If $D$
commutes with $C$, then $M=DC$ and $M^2=I$ imply
$D=|C|^{-1}$, where $|C|=(C^2)^{1/2}$. Hence $D$ commutes
with $H$ and $A=H$, contrary to hypothesis. In particular $C$
cannot be scalar.

The only multiplicity pattern left is $3+1$. Write
\[
 C=\alpha I_4+(\beta-\alpha)vv^{\mathsf T},\qquad
 v\in\R^4,\quad v^{\mathsf T}v=1,\quad \alpha\ne\beta .
\]
For distinct indices in the support of $v$, the off-diagonal
entries of $CDC=D^{-1}$ give
\[
 0=\alpha(d_i+d_j)+(\beta-\alpha)v^{\mathsf T}Dv,\qquad d_i=D_{ii}.
\]
For at least three indices, subtraction forces all $d_i$ on
the support to be equal since $\alpha\ne0$. Then $D$ commutes
with $C$, as it does for support of size one. Thus the support
has size two. Reorder it last. On the first two coordinates
$D=|\alpha|^{-1}I_2$ by the diagonal entries of $CDC=D^{-1}$.

Choose a real unit vector $w$ perpendicular to $v$ on its support.
In the basis $(e_1,e_2,w,v)$, commutation with $C$ gives
\[
 H=\begin{pmatrix}H_0&h&0\\h^\dagger&a&0\\0&0&b\end{pmatrix},
 \qquad H_0=H_0^\dagger,\quad a,b\in\R .
\]
Diagonalize $H_0$ unitarily and adjust the two eigenvector phases
so that the transformed $h$ is real. This unitary acts only on
the first two coordinates and commutes with $L$. Returning to
the original real basis on the last two coordinates keeps the
transformed $H$ real. Conjugating by the real $L$ now shows that
the same unitary makes $A$ real. Hence $A\in\US$, proving
\eqref{eq:four-diagonal-JS}. The alternative $\US$ is essential,
as $\wcode{403S|S}$ in \cref{thm:full-three-110} shows.

\paragraph{Twenty-nine representatives from other constructions.}
Of the remaining $37$ witnesses, seventeen are the matrices
in rows $1,3,5$--$11,13$--$16,18$--$21$ of
\cref{tab:four-signed-witnesses}. Here we use only the matrices
and their full code column. Their direct verification is given
below. The next twelve are
\[
\begin{array}{ll}
 \text{Full positions}&\text{Construction}\\\hline
 \wcode{011B|S},\ \wcode{012B|B}&
   \cref{prop:gi-uv-split,sec:gi-ju-endpoint}\\
 \wcode{012S|S},\ \wcode{0120|-}&
   \eqref{eq:gi-ej-four},\ \eqref{eq:gi-jv-four}\\
 \wcode{013O|B},\ \wcode{0230|-}&
   \eqref{eq:UA-minus-without-plus},\ \eqref{eq:junction-minimal-M4}\\
 \wcode{023B|B},\ \wcode{023O|B}&\eqref{eq:eu-pair}\\
 \wcode{123B|B},\ \wcode{223B|B},\ \wcode{323B|B}&\cref{prop:gi-rub}\\
 \wcode{403S|S}&\cref{thm:full-three-110}
\end{array}
\]
In the first sum use $t=5$. For the seventeen table rows the
following gives a direct check of the full refinements.
Compute the square-free part $q$ of $\chi_A$ and count its real
roots. For real spectrum evaluate $q(A)$ and $Aq(A)$ to separate
$s=1,2$ from the diagonalizable case. For the latter use the
diagonal metric test and Hermiticity. For $B=A^\dagger,A^*,A^{\mathsf T}$
use the two equations $AT=TB$, $A^\dagger T=TB^\dagger$, with
real or symmetric unknowns when required. Given a basis $T_i$,
the test is $\det(\sum x_iT_i)\not\equiv0$ by
\cref{thm:matched-polar}. For $\EE$ use only $AT=TA^*$ with
$T$ real. In rows $5$--$9$ the real solution space is a line
with negative scalar square on every nonzero element.
For the $e=2$ rows $10,11,13,16,20,21$ use the explicit parities
accompanying \cref{tab:four-signed-witnesses}. Each remaining
row has identically singular real solution space.
The full tests, including the diamond arms, are repeated
from the entries in the verification below.

\paragraph{Eight representatives from two families of diagonal phase changes.}
Write $F=\left(\begin{smallmatrix}0&1\\1&0\end{smallmatrix}\right)$,
$z=(3+4\mathrm i)/5$ and $T[D]=DTD^\dagger$ with $D$ diagonal unitary.
Put
\[
 N=\begin{pmatrix}
 0&2&\mathrm i&1\\0&0&0&0\\0&1&\mathrm i&1\\0&-\mathrm i&2&-\mathrm i
 \end{pmatrix},\qquad
 T=\wmat{4230|-}\ \text{of \eqref{eq:H-neighbour-four}}.
\]
Here $N=B_{15}$ of \eqref{eq:optimal-N}. With
$P=I_4+E_{13}-E_{42}$ one has
\[
 P^{-1}NP=J_2(0)\oplus
  \begin{pmatrix}\mathrm i&1\\2&-\mathrm i\end{pmatrix}.
\]
Thus $s=2$ for $N$, while $s=4$ for $T$. These depths are unchanged
by the phase changes since positive diagonal metrics commute with
$D$. Both matrices belong to $\mathcal J\setminus\UA$.
For $N$ the adjoint coefficient is $M_N=I_2\otimes F$, and
$\operatorname{Im}\tr(N^3N^\dagger N(N^\dagger)^2)=-5$ excludes
$\UA$, since unitary similarity to $N^*$ would make this trace
real. For $T$ use $M_T=F\otimes I_2$ and the argument following
\eqref{eq:H-neighbour-four}. Thus $v=\varnothing$ by the product
rule. The complex matched adjoint systems have rank $15$ in both
cases, by row reduction with $L(A,A^\dagger)$ above. Hence their
kernels after the phase change are the lines through $DM_ND^\dagger$
and $DM_TD^\dagger$. Each generator below is either real
symmetric or has two entries with nonreal ratio. This distinguishes $j=3$ from $j=1$.

The last column records the dimension of the real solution space
of $AS=SA^*$ by row reduction of $\mathcal L(A)$.
\[
\begin{array}{c|c|c|c}
 \text{Matrix}&\text{Diagonal of }D&\text{Full position}&
 \dim_{\R}\ker\mathcal L(A)\\\hline
 N[D]&(1,1,1,1)&\wcode{2230|-}&3\\
     &(1,1,\mathrm i,1)&\wcode{2210|-}&2\\
     &(z,1,1,1)&\wcode{2010|-}&1\\
     &(1,1,\mathrm i,\mathrm i)&\wcode{2030|-}&1\\\hline
 T[D]&(1,1,1,1)&\wcode{4230|-}&3\\
     &(\mathrm i,1,1,1)&\wcode{4010|-}&0\\
     &(1,1,z,z)&\wcode{4210|-}&1
\end{array}
\]
The two lines for $N[D]$ are spanned by $E_{12}$, so admit
no invertible element. Real parities for the first two rows are
\[
 P\left(I_2\oplus\frac1{\sqrt2}
  \begin{pmatrix}0&1\\2&0\end{pmatrix}\right)P^{-1},\qquad
 I_2\oplus\begin{pmatrix}-1&0\\2&1\end{pmatrix}.
\]
For $T$ the untwisted parity is given in \eqref{eq:H-neighbour-four}
and the last line is spanned by
$\left(\begin{smallmatrix}0&16F\\F&0\end{smallmatrix}\right)$
with square $16I_4$. No orthogonal parity can occur since $u=0$.
Finally $N+I_4$ moves the length-two chain to one without changing
the witness equations, giving $\wcode{1230|-}$. This completes
the $29+8=37$ representatives.

\paragraph{The four new exterior positions.}
The four positions outside $\CC$ at size three persist by adjoining
a disjoint real scalar. By \cref{tab:gi-ambient} the four additional
positions at size four all belong to $\CC\setminus\GG$. For explicit
Gaussian integer witnesses put
\[
 A(B)=(\mathrm i I_2+B)\oplus(-\mathrm i I_2),\quad
 F=\begin{psmallmatrix}0&1\\1&0\end{psmallmatrix},\quad
 Z=\diag(1,-1),\quad J_0=ZF.
\]
The representatives are
\[
\begin{array}{c|l}
 v & \text{Matrix}\\\hline
 \varnothing & \diag(\mathrm i,\mathrm i,-\mathrm i,-\mathrm i)+E_{12}+E_{23}\\
 \sqdepth & A(3F+\mathrm i(5Z-4J_0))\\
 \bothdepth & A(N_2)\\
 3 & A(F+\mathrm i Z)
\end{array}
\]
All three $B$ are nonzero and square to zero. The first matrix is
block upper triangular with disjoint diagonal-block spectra.
Consequently all four have characteristic polynomial $(t^2+1)^2$
and Jordan partitions $(2)$ at $\mathrm i$ and $(1,1)$ at
$-\mathrm i$. The last matrix is \eqref{eq:symmetric-Jordan-mismatch},
and $F\oplus I_2$ works for the nonsymmetric third matrix.

The second matrix belongs to $\VS$ by the size-two result on
each block. A real orthogonal transpose coefficient must respect
the disjoint blocks. On the first it commutes with the real
part $3F$, leaving only $\pm I_2,\pm F$. The skew term in the
imaginary part excludes $\pm I_2$. The $5Z$ term excludes $\pm F$
because $FZF=-Z$ and $FJ_0F=-J_0$. This gives only the square.
For the first matrix direct multiplication gives
$\tr([A,A^\dagger]^3)=-12$, whereas transposition reverses this
trace and unitary similarity preserves it. Thus $v=\varnothing$.
The four exterior positions at size three and the four here exhaust
the eight exterior candidates.

\paragraph{Sharpness for the remaining seven exclusions.}
The three double-frame thresholds were attained in
\cref{sec:four-overlap-real}. For the other positions with $j=2$
let $L_2=\mathrm i\left(\begin{smallmatrix}0&2\\-1&0\end{smallmatrix}\right)$
of code $\wcode{432B|B}$. For the three square-frame positions take
\[
 W\oplus(20I_2+L_2),\quad W\text{ in rows }12,20,24
 \text{ of \cref{tab:small-catalogue-three-witnesses}}.
\]
In order, $W$ has code $\wcode{203S|S},\wcode{303S|S},\wcode{503S|S}$.
The spectra are disjoint by the characteristic polynomials in the
table. Hence every intertwining test splits. The second block
forces $j=2$ and makes the last sum non-Hermitian while preserving
a positive diagonal metric. The results are
$\wcode{202S|S},\wcode{302S|S},\wcode{402S|S}$ at five.
For $\wcode{2020|-},\wcode{3020|-}$ at six replace $20$ by $100$
and $W$ by $N[\diag(1,1,\mathrm i,\mathrm i)]$ and row $19$ of
\cref{tab:four-signed-witnesses}, respectively. Both first blocks
exclude $\UA$. The same disjointness argument gives the asserted codes.

For the two remaining positions use $A_k=L_k^{-1}H_kL_k$ with
Hermitian $H_k$. Write $\mathbf 1_{pq}$ for the $p$ by $q$
all-ones matrix. For $k=5$ take
\[
 \begin{aligned}
 L_5&=\diag(1,2,1/2,3,1/3),\qquad M_5=\diag(1,F,F),\\
 H_5&=\begin{pmatrix}
 0&\mathrm i\mathbf 1_{12}&\mathrm i\mathbf 1_{12}\\
 -\mathrm i\mathbf 1_{21}&2I_2&\mathrm i\mathbf 1_{22}\\
 -\mathrm i\mathbf 1_{21}&-\mathrm i\mathbf 1_{22}&4I_2
 \end{pmatrix}.
 \end{aligned}
\]
For $k=6$ put
\[
 \begin{gathered}
 L_6=\diag(1,2,3,1,1/2,1/3),\qquad M_6=J_0\otimes I_3,\\
 B=\diag(0,1,2),\quad C=\begin{pmatrix}
 3&\mathrm i&\mathrm i\\-\mathrm i&4&\mathrm i\\
 -\mathrm i&-\mathrm i&5
 \end{pmatrix},\qquad
 H_6=\begin{pmatrix}B+C&-\mathrm i(B-C)\\
 \mathrm i(B-C)&B+C\end{pmatrix}.
 \end{gathered}
\]
Both $A_k$ are non-Hermitian, have diagonal metric $L_k^2$ and
satisfy $A_k M_k=M_k A_k^\dagger$. For $A=X+\mathrm iY$ direct
multiplication and real row reduction give
\[
 \begin{array}{c|rrr}
 k&\tr([X,Y]^3)&\operatorname{Im}\tr(A^3A^\dagger A(A^\dagger)^2)
 &\rank_{\R}R(L(A,A^\dagger))\\\hline
 5&-384&24800/9&24\\
 6&-192&505000&35
 \end{array}
\]
Here the stacked systems use $I_k$ in place of $I_4$.
The first trace would vanish in $\EE$ since a real coefficient
conjugates $[X,Y]$ to $-[X,Y]$. The second test excludes $\UA$ and therefore
$\VT$ in $\mathcal J$. Each real matched adjoint kernel is the
line through $M_k$, symmetric at five and skew at six. This
gives $\wcode{4030|-}$ and $\wcode{4020|-}$ respectively.
Together with the lower bounds this proves
\eqref{eq:four-ten-exclusions} and completes the classification.
\end{proof}

\paragraph{Exact verification.}
The script \texttt{anc/\allowbreak size\_four\_catalogue.py}
reconstructs the $192$ candidates, checks all $182$ witnesses from
their entries and compares the interior codes with
\cref{tab:four-full-codes}. It also checks witnesses at the ten
first sizes in \eqref{eq:four-ten-exclusions}.
The file \texttt{anc/\allowbreak size\_four\_catalogue.csv} gives each decision,
minimum size and, for each positive case, the $32$ rational entries
of the real and imaginary parts in row order.

\begin{corollary}[The full catalogue at size five]
\label{cor:full-five-187}
The full size-five catalogue consists of the $182$ size-four
positions together with
\[
 \wcode{202S|S},\quad\wcode{302S|S},\quad\wcode{402S|S},\quad
 \wcode{4030|-},\quad\wcode{010B|-}.
\]
In particular $N_{21}(5)=179+8=187$.
\end{corollary}
\begin{proof}
Of the original $192$, exactly $186$ occur at five by
\cref{thm:full-four-182,sec:witness-extension-rule}. The $197$
candidates of \cref{cor:three-better-bounds} add just five
positions. Indeed the only new overlap in \cref{prop:gi-uv-split}
has $e<3$, $u=\bothdepth$ and $v=\varnothing$. This forces $j=0$.
For $e=1$ the only choice is $s=0$, and for $e=2$ the choices
are $s=0,1,2,3$ by \cref{prop:gi-rub}. The first case is realized
by $(5I_2+J_0+\mathrm i Z)\oplus(E_{12}+2E_{23})$, with the
last two matrix units of order three, by \cref{prop:gi-uv-split}.

We rule out all four $e=2$ choices at once. Normalize the real
orthogonal conjugation coefficient. Its skew part is nonempty,
since the whole matrix has no orthogonal parity. If the skew
block has size four, \cref{prop:diamond-pairing} makes that
block unitarily similar to $B\oplus B^*$ for some $2$ by $2$
matrix $B$. Both summands belong to $\VS$, as does the
remaining scalar. Thus $v\ne\varnothing$.

Otherwise the skew block is a plane
$D=aI_2+bJ_0+\mathrm iY$ with $Y=cZ+dF$ and real coefficients,
and $A=D\oplus A_+$ with $A_+\in\PTO$ in this real orthonormal
basis. If $Y=0$ or $b=0$ the plane has orthogonal parity, using
$I_2$ or a reflection reversing $Y$. Otherwise the real
commutant of $D$ consists only of scalars. Indeed commuting
with its real part gives $xI_2+yJ_0$, and commuting with
$Y\ne0$ forces $y=0$.

For any $m$ by $m$ matrix $T$ put
\[
 \mathcal W(T)=\{R\in M_{m,2}(\R):TR=RD\}.
\]
If $T$ has real parity $\mathcal P$, the map
$R\mapsto\mathcal P R J_0$ preserves $\mathcal W(T)$ because
$D^*J_0=J_0D$. Its square is $-I$, so $\dim_{\R}\mathcal W(T)$
is even. Applying this to $A_+$ and to $A$ contradicts
\[
 \dim_{\R}\mathcal W(A)=1+\dim_{\R}\mathcal W(A_+).
\]
Thus the plane cannot obstruct orthogonal parity when $A\in\PP$.
Only one of the five new candidates survives, giving $186+1=187$.
\end{proof}
\FloatBarrier

\subsection{Exact patterns at sizes six and seven}
\label{sec:full-six-classification}
The two sizes have the same list of $251$ candidates by
\cref{cor:three-better-bounds}. A single joint restriction accounts
for the entire difference between this list and the realized codes.

\begin{theorem}[The nine missing positions and their first occurrences]
\label{thm:full-six-242}
For $n\leq7$ one has
\begin{equation}
 \boxed{\RR\cap\EE\cap\JO\subseteq\PP\cup\JS.}
 \label{eq:six-joint-obstruction}
\end{equation}
Among the $251$ candidates at $n=6,7$, exactly the following
nine are impossible. Each has minimum size eight.
\begin{equation}
 \begin{array}{c|ccc}
 s &(u,v)=(0,\varnothing)&(\sqdepth,\sqdepth)&(\bothdepth,\bothdepth)\\\hline
 1&\wcode{1120|-}&\wcode{112S|S}&\wcode{112B|B}\\
 2&\wcode{2120|-}&\wcode{212S|S}&\wcode{212B|B}\\
 3&\wcode{3120|-}&\wcode{312S|S}&\wcode{312B|B}
 \end{array}
 \label{eq:six-missing}
\end{equation}
Thus $55$ positions first occur at six and none at seven. The
interior counts, with the inherited row taken from size five, are
\[
\begin{array}{c|rrrrrrr|r}
 s&0&1&2&3&4&5&6&\text{Total}\\\hline
 \text{Candidates}&71&47&47&47&28&2&1&243\\
 \text{Inherited}&65&30&29&29&23&2&1&179\\
 \text{First at six}&6&14&15&15&5&0&0&55\\\hline
 \text{Realized}&71&44&44&44&28&2&1&234
\end{array}
\]
The eight exterior positions are unchanged from size four. In each
of $M_n(\C)\setminus\CC$ and $\CC\setminus\GG$ the possible values
are $v=\varnothing,\sqdepth,\bothdepth,3$. Consequently
\[
 \boxed{N_{21}(6)=N_{21}(7)=234+8=242.}
\]
\end{theorem}

\begingroup\small
\renewcommand{\arraystretch}{1.06}
\begin{longtable}{@{\extracolsep{\fill}}cccccccr@{}}
\caption{All $234$ interior codes at sizes six and seven. Fix the exact
$(e,j,u)$ on the left and read the possible $s$ in the column
for $v$. A dash means the cell is empty. No other choices occur.}
\label{tab:six-full-codes}\\
\toprule
$e$ & $j$ & $u$ & $\varnothing$ & $\sqdepth$ & $\bothdepth$ & $3$ & Count\\\midrule\endfirsthead
\multicolumn{8}{l}{\small Sizes six and seven, continued. Cells list $s$ for each $v$.}\\
\toprule
$e$ & $j$ & $u$ & $\varnothing$ & $\sqdepth$ & $\bothdepth$ & $3$ & Count\\\midrule\endhead
\bottomrule\endfoot
$0$ & $0$ & $0$ & $0,1,2,3,4$ & $0,1,2,3,4$ & $0,1,2,3$ & $0,1,2,3$ & 18\\
$0$ & $0$ & $1$ & $0$ & -- & -- & -- & 1\\
$0$ & $0$ & $\sqdepth$ & $0,1,2,3,4$ & -- & -- & -- & 5\\
$0$ & $1$ & $0$ & $0,1,2,3,4$ & -- & -- & -- & 5\\
$0$ & $1$ & $1$ & -- & $0$ & $0$ & -- & 2\\
$0$ & $1$ & $\sqdepth$ & -- & $0,1,2,3,4$ & $0,1,2,3$ & -- & 9\\
$0$ & $2$ & $0$ & $0,1,2,3,4$ & -- & -- & -- & 5\\
$0$ & $2$ & $1$ & -- & $0$ & -- & -- & 1\\
$0$ & $2$ & $\sqdepth$ & -- & $0,1,2,3,4$ & -- & -- & 5\\
$0$ & $3$ & $0$ & $0,1,2,3,4$ & -- & -- & -- & 5\\
$0$ & $3$ & $1$ & -- & $0$ & -- & -- & 1\\
$0$ & $3$ & $\sqdepth$ & -- & $0,1,2,3,4,5$ & -- & -- & 6\\
\midrule
$1$ & $0$ & $0$ & $0,1,2,3$ & $0,1,2,3$ & $0,1,2,3$ & -- & 12\\
$1$ & $0$ & $1$ & $0$ & -- & -- & -- & 1\\
$1$ & $0$ & $\bothdepth$ & $0,1,2,3$ & -- & -- & -- & 4\\
$1$ & $0$ & $\cirdepth$ & $0$ & -- & -- & -- & 1\\
$1$ & $0$ & $\sqdepth$ & $0,1,2,3$ & -- & -- & -- & 4\\
$1$ & $1$ & $0$ & $0,1,2,3$ & -- & -- & -- & 4\\
$1$ & $1$ & $1$ & -- & $0$ & $0$ & -- & 2\\
$1$ & $1$ & $\bothdepth$ & -- & $0,1,2,3$ & -- & -- & 4\\
$1$ & $1$ & $\cirdepth$ & -- & $0$ & -- & -- & 1\\
$1$ & $1$ & $\sqdepth$ & -- & $0,1,2,3$ & $0,1,2,3$ & -- & 8\\
$1$ & $2$ & $0$ & $0$ & -- & -- & -- & 1\\
$1$ & $2$ & $1$ & -- & $0$ & -- & -- & 1\\
$1$ & $2$ & $\bothdepth$ & -- & -- & $0$ & -- & 1\\
$1$ & $2$ & $\cirdepth$ & -- & -- & $0$ & $0$ & 2\\
$1$ & $2$ & $\sqdepth$ & -- & $0$ & -- & -- & 1\\
$1$ & $3$ & $0$ & $0,1,2,3$ & -- & -- & -- & 4\\
$1$ & $3$ & $1$ & -- & $0$ & -- & -- & 1\\
$1$ & $3$ & $\bothdepth$ & -- & -- & $0,1,2,3$ & -- & 4\\
$1$ & $3$ & $\cirdepth$ & -- & -- & $0$ & -- & 1\\
$1$ & $3$ & $\sqdepth$ & -- & $0,1,2,3$ & -- & -- & 4\\
\midrule
$2$ & $0$ & $0$ & $0,1,2,3,4$ & $0,1,2,3,4$ & $0,1,2,3,4$ & -- & 15\\
$2$ & $0$ & $1$ & $0$ & -- & -- & -- & 1\\
$2$ & $0$ & $\bothdepth$ & $0,1,2,3,4$ & -- & -- & -- & 5\\
$2$ & $0$ & $\cirdepth$ & $0$ & -- & -- & -- & 1\\
$2$ & $0$ & $\sqdepth$ & $0,1,2,3,4$ & -- & -- & -- & 5\\
$2$ & $1$ & $0$ & $0,1,2,3,4$ & -- & -- & -- & 5\\
$2$ & $1$ & $1$ & -- & $0$ & $0$ & -- & 2\\
$2$ & $1$ & $\bothdepth$ & -- & $0,1,2,3,4$ & -- & -- & 5\\
$2$ & $1$ & $\cirdepth$ & -- & $0$ & -- & -- & 1\\
$2$ & $1$ & $\sqdepth$ & -- & $0,1,2,3,4$ & $0,1,2,3,4$ & -- & 10\\
$2$ & $2$ & $0$ & $0,1,2,3,4$ & -- & -- & -- & 5\\
$2$ & $2$ & $1$ & -- & $0$ & -- & -- & 1\\
$2$ & $2$ & $\bothdepth$ & -- & -- & $0,1,2,3,4$ & -- & 5\\
$2$ & $2$ & $\cirdepth$ & -- & -- & $0$ & -- & 1\\
$2$ & $2$ & $\sqdepth$ & -- & $0,1,2,3,4$ & -- & -- & 5\\
$2$ & $3$ & $0$ & $0,1,2,3,4$ & -- & -- & -- & 5\\
$2$ & $3$ & $1$ & -- & $0$ & -- & -- & 1\\
$2$ & $3$ & $\bothdepth$ & -- & -- & $0,1,2,3,4$ & -- & 5\\
$2$ & $3$ & $\cirdepth$ & -- & -- & $0$ & -- & 1\\
$2$ & $3$ & $\sqdepth$ & -- & $0,1,2,3,4$ & -- & -- & 5\\
\midrule
$3$ & $0$ & $\bothdepth$ & $0,1,2,3,4$ & -- & -- & -- & 5\\
$3$ & $1$ & $\bothdepth$ & -- & $0,1,2,3,4$ & -- & -- & 5\\
$3$ & $2$ & $\bothdepth$ & -- & -- & $0,1,2,3,4$ & -- & 5\\
$3$ & $3$ & $\bothdepth$ & -- & -- & $0,1,2,3,4,5$ & $0,1,2,3,6$ & 11\\
\midrule
\multicolumn{7}{r}{Total inside $\GG$}&234\\
\end{longtable}
\endgroup

\paragraph{Separating inherited and additional codes.}
The $187$ codes of \cref{cor:full-five-187} persist. Another
six have already been shown to start at six in
\eqref{eq:four-ten-exclusions}. Remove these $193$ positions
from the candidate list. The $58$ remaining candidates split
as follows, with each line specifying exact values within this
remaining list.
\[
\begin{array}{l|rrr}
 &\text{Candidates}&\text{Excluded}&\text{Realized}\\\hline
 1\le s\le3,\ e=1,\ j=2 &9&9&0\\
 1\le s\le3,\ e=1,\ j=3,\ u=\bothdepth &3&0&3\\
 1\le s\le3,\ e=1,\ j\ne2,\ (u,v)\in\mathcal L &18&0&18\\
 1\le s\le3,\ e=1,\ \text{remaining}&15&0&15\\
 s=4&4&0&4\\
 j=0,\ u\ne0,\ \text{remaining}&9&0&9\\\hline
 \text{Total}&58&9&49
\end{array}
\]
Here $\mathcal L=\{(\sqdepth,\varnothing),(\sqdepth,\sqdepth),
(\sqdepth,\bothdepth),(0,\sqdepth),(0,\bothdepth)\}$.
For example, at each of $s=1,2,3$ there are sixteen new
candidates. The first four rows take $3$, $1$, $6$ and $5$
respectively. The sixteenth has $e=2$ and belongs to
the last row. We prove the obstruction first, then construct the
$49$ surviving positions. All calculations with real similarity
in the two lemmas concern parity and the specified forms. We
do not assume that real similarity preserves orthogonal witnesses.

\paragraph{Why the nine excluded cases go together.}
The candidates in \eqref{eq:six-missing} have precisely $e=1$,
$j=2$ and real spectrum. The first step is to make two real forms
compatible. We do not assume that the spectrum is simple.

\begin{lemma}[Normalization on the six-dimensional obstruction]
\label{lem:six-skew-normal}
Let $A=X+\mathrm iY\in\RR\cap(\EE\setminus\PP)$ have size six.
Every real matrix commuting with $X$ and $Y$ has a single distinct
eigenvalue, which is real. In particular $A$ has no nontrivial
direct-sum decomposition by real similarity.
If also $A\in\JO\setminus\JS$, there exist a real invertible
skew-symmetric form $O$ and a real matrix $J$ such that
\[
 A^\dagger O=OA,\qquad AJ=JA^*,\qquad J^2=-I,\qquad
 J^{\mathsf T}OJ=O.
\]
\end{lemma}
\begin{proof}
\emph{The real commutant.}
By \cref{prop:ER-normal-form,lem:ER-negative-four-parity},
the negative-square summand must occupy all six dimensions.
Choose $J$ with $J^2=-I$ and $AJ=JA^*$. Write
$\mathcal D=\{T\in M_6(\R):TX=XT,\ TY=YT\}$.
Conjugation by $J$ is an involution on $\mathcal D$.
Write each $T=E+B$ as the sum of its even and odd parts,
so $EJ=JE$ and $BJ=-JB$.

An even element has only one real primary component. Indeed
a proper primary splitting would be preserved by $X,Y,J$.
Each summand would have even dimension less than six and would
admit parity by \cref{lem:ER-negative-four-parity}. Combining
these parities contradicts $A\notin\PP$. If the single irreducible
factor were quadratic, real polynomial interpolation on the two
conjugate eigenvalues, prescribing $\pm\mathrm i$ and zero higher
derivatives through the Jordan orders, would give $R\in\R[E]$
with $R^2=-I$. Then $RJ$ would be a real parity. Thus $E$ has
just one eigenvalue $\alpha\in\R$.

Now $B^2$ is even with one eigenvalue $\beta\in\R$. If $\beta\ne0$,
put $B_0=B(\operatorname{sgn}(\beta) B^2)^{-1/2}$, using the real
finite Taylor series at $|\beta|$. It remains odd and has square
$\operatorname{sgn}(\beta)I$. For positive sign $B_0J$ is a real
parity. For negative sign $B_0$ and $J$ are anticommuting complex
structures, making $\R^6$ a quaternionic vector space, impossible
since four does not divide six. Thus $B$ is nilpotent.
Odd matrices have zero trace, so
\[
 \tr T=6\alpha,\qquad \tr T^2=6\alpha^2.
\]
An idempotent in $\mathcal D$ must therefore have rank zero or six.
This rules out every proper real primary splitting of an arbitrary
$T$. A single nonreal conjugate pair would again yield a real
polynomial in $T$ squaring to $-I$, contradicting the nonnegative
trace of the square of every element of $\mathcal D$.

\emph{Compatibility with the skew form.}
Take any real orthogonal adjoint coefficient $O_0$. Then $O_0^2$
commutes with $A$ and lies in $\mathcal D$. As a normal matrix
with a single real eigenvalue it is $I$ or $-I$. The first
choice would put $A$ in $\JS$, so $O_0^{\mathsf T}=-O_0$ and
$A^\dagger O_0=O_0A$. The form $J^{\mathsf T}O_0J$ satisfies
the same adjoint equation, by $AJ=JA^*$ and its transpose.
Set
\[
 O_\pm=\tfrac12(O_0\pm J^{\mathsf T}O_0J).
\]
Then $J^{\mathsf T}O_\pm J=\pm O_\pm$. The skew form $O_-$
is singular. Indeed its complex bilinear extension vanishes
between the $\mathrm i$ and $-\mathrm i$ eigenspaces of $J$,
and its restriction to each is skew of odd order three.
Now $O_0^{-1}O_-$ commutes with $A$ and is real and singular.
By the first assertion it is nilpotent. Consequently
$O=O_+=O_0(I-O_0^{-1}O_-)$ is invertible and has all the
required properties.
\end{proof}

\paragraph{Parity on the six-dimensional skew block.}
\begin{lemma}\label{lem:six-skew-parity}
Suppose $A\in M_6(\C)$ has real spectrum and admits real matrices
$J,O$ with
\[
 AJ=JA^*,\quad J^2=-I,\qquad
 A^\dagger O=OA,\quad O^{\mathsf T}=-O,\quad \det O\ne0,\quad
 J^{\mathsf T} O J=O .
\]
Then $A\in\PP$. Consequently, by \cref{lem:six-skew-normal}, no
size-six real-spectrum matrix has $e=1$ and $j=2$.
\end{lemma}
\begin{proof}
A real change of basis acts by similarity on $A,J$ and by congruence
on the form $O$. Choose it to give
$J=\begin{psmallmatrix}0&I_3\\-I_3&0\end{psmallmatrix}$.
Then $OJ=JO$, so both $A$ and $O$ have the quaternionic representation
\[
 \rho(U+V\mathbf j)=
 \begin{pmatrix}U&V\\-V^*&U^*\end{pmatrix},\qquad
 \mathbf j z=z^*\mathbf j\quad(z\in\C).
\]
Here $\mathbf i,\mathbf j,\mathbf k=\mathbf i\mathbf j$ are quaternion
units. In particular $\rho(\mathbf j I_3)=J$ and
$\rho(\mathbf i I_3)=\diag(\mathrm i I_3,-\mathrm i I_3)$.
The map $\rho$ respects products and adjoints. Use right quaternionic
vector spaces and write $\mathsf A,\mathsf O$ for the quaternionic
matrices representing $A,O$. We have $\mathsf O^\dagger=-\mathsf O$
and $\mathsf A$ is self-adjoint for
$[x,y]=x^\dagger\mathsf O y$.

\emph{Simultaneous reduction of the matrix and the form.}
There is a quaternionic basis $W$ in which
\[
 W^{-1}\mathsf A W=N,\qquad W^\dagger\mathsf O W=\mathbf i F ,
\]
where $N$ is a real Jordan matrix and $F$ is the direct sum of the
exchange matrices for its individual blocks. To see this, use the
real primary decomposition, available since a product of powers
of real linear factors annihilates $\mathsf A$. Different primary
components are orthogonal. Indeed a power of $\mathsf A-\lambda I$
annihilates one and is invertible on the others, and may be moved
across the form. Each restriction is therefore nondegenerate.

On one component put $D=\mathsf A-\lambda I$ and choose $m$ with
$D^m=0\ne D^{m-1}$. There is a vector $y$ with
$[y,D^{m-1}y]\ne0$. Otherwise the nonzero skew-Hermitian form
$[x,D^{m-1}y]$ would vanish on the diagonal. Polarizing at $x+y$
would force all its values to be real, and replacing $y$ by
$y\mathbf i$ would force them all to be zero. By a right quaternionic
scaling of $y$, normalize its nonzero imaginary value to
$\mu_{m-1}=\mathbf i$, where $\mu_k=[y,D^k y]$.
For $r=1,\ldots,m-1$, replace $y$ by
\[
 y+D^r y q,\qquad q=\tfrac12\mathbf i\,\mu_{m-1-r}.
\]
This keeps the higher moments fixed and adds
$\mathbf i q+\overline q\,\mathbf i=-\mu_{m-1-r}$ to
$\mu_{m-1-r}$, where the bar denotes quaternion conjugation.
The chain $(D^{m-1}y,\ldots,Dy,y)$ now has Gram matrix $\mathbf i F_m$
with $F_m$ the exchange matrix. Its orthogonal complement is invariant.
Iteration gives the stated reduction, including defective matrices.

\emph{The transformed complex structure.}
Put $Z=W^{-1}(\mathbf j I_3)W$. We have
$Z^2=-I$ and $Z^\dagger\mathbf i F=-\mathbf i F Z$.
Writing $Z=\mathbf i H+V\mathbf j$ with $H,V\in M_3(\C)$ gives
\[
 H^\dagger F=FH,\qquad V^{\mathsf T}F=-FV,\qquad
 H^2+VV^*=I,\qquad HV=VH^*.
\]
Thus $T=VF$ satisfies $T^{\mathsf T}=-T$ and $HT=TH^{\mathsf T}$.
If $T\ne0$, it has rank two. The skew matrix $HT$ vanishes on
$\ker T$, so $HT=aT$ for a scalar $a$. Indeed, skew forms on the
two-dimensional quotient by $\ker T$ span a one-dimensional space.
Hence $H$ acts by $a$ on $\operatorname{im}T$. This scalar is real,
since a nonreal eigenspace of an $F$-self-adjoint matrix is totally
isotropic for $F$, and a nondegenerate Hermitian form in dimension
three has no totally isotropic plane. If $T=0$, then $H^2=I$ and
one of its two possible eigenvalues $a=\pm1$ likewise has eigenspace
of dimension at least two.

In either case $F(H-aI)$ is Hermitian of rank at most one, whence
\[
 H=aI+bww^\dagger F,\qquad b\in\R,\quad 0\ne w\in\C^3.
\]
When $T\ne0$ we can require $\operatorname{im}T=\ker(w^\dagger F)$.
For $b\ne0$ this follows from $HT=aT$, and for $b=0$ choose $w$
accordingly.

\emph{A basis making both coefficients real.}
We may replace $W$ by $WR$ for any complex $R$ commuting with $N$
and satisfying $R^\dagger F R=F$. This sends
\[
 H\longmapsto R^{-1}HR,\quad w\longmapsto R^{-1}w,\quad
 V\longmapsto R^{-1}VR^*,\quad
 T\longmapsto R^{-1}T R^{-\mathsf T}.
\]
On each length-$m$ chain with nilpotent upper Jordan shift $D_m$
we may use the factors
$\exp(\mathrm i t D_m^r)$ for real $t$ and $0\leq r<m$,
since $D_m^{\mathsf T}F_m=F_mD_m$.
First make the last nonzero coordinate $w_\ell$ of the chain real
by a scalar phase. Successively for $r=1,\ldots,\ell-1$, the inverse
factor changes coordinate $\ell-r$ by $-\mathrm i t w_\ell$ and
leaves all later coordinates fixed. Thus $w$ can be made real and
$H$ is then real. When $T\ne0$ its image is now a plane defined
over $\R$. A skew matrix of rank two with this image is a complex
multiple of $xy^{\mathsf T}-yx^{\mathsf T}$ for a real basis $x,y$
of the plane. A final common phase $R=\mathrm{e}^{\mathrm i t}I$ scales $T$
by $\mathrm{e}^{-2\mathrm i t}$ and leaves $H$ fixed. We can therefore take
$T$ and $V=TF$ real as well.

\emph{Returning to real parity.}
Now $\mathbf k I_3$ commutes with $N$ and anticommutes with
$Z=\mathbf i H+V\mathbf j$. For the final $W$ put
$B=\rho(W(\mathbf k I_3)W^{-1})$. Then $B^2=-I$, $AB=BA$ and
$BJ=-JB$. Its quaternionic representation also gives $BJ=JB^*$,
so $B^*=-B$. Thus $P=\mathrm i B$ is a real involution commuting
with $A$ and anticommuting with $J$. The real matrix
$\mathcal P=PJ$ satisfies $\mathcal P^2=I$ and
$A\mathcal P=\mathcal P A^*$, as required.
\end{proof}

\begin{proof}[Completion of the proof of \cref{thm:full-six-242}]
\emph{Extension of the obstruction through size seven.}
For $n\leq5$ use \cref{cor:ER-real-collapse}. At six the two
preceding lemmas prove \eqref{eq:six-joint-obstruction}.
At seven suppose $A\in\RR\cap\EE\cap\JO$ lies outside both
$\PP$ and $\JS$. The real decomposition of \cref{prop:ER-normal-form}
must have a negative-square part of size six, since a smaller
part admits parity by \cref{lem:ER-negative-four-parity}.
The complementary line has a real eigenvalue and admits parity.
Thus the six-dimensional summand $B$ lies in
$\RR\cap(\EE\setminus\PP)$.
The direct sum here need not be orthogonal.

Independently, choose a real orthogonal adjoint coefficient $O$.
The real subspace $\ker(O^2+I)$ and its orthogonal complement
give a reducing decomposition for $A$. The kernel is nonzero,
since otherwise the symmetric part of $O$ is invertible and
its polar factor gives $\JS$. Both summands are nonzero because
the kernel has even dimension. Let $P_1,P_2$ be the two real
orthogonal projections, and let $\iota,\pi$ be inclusion and
projection for the earlier summand $B$. Then
\[
 T_1+T_2=I_6,\qquad T_i=\pi P_i\iota .
\]
Both $T_i$ are real and commute with $B$. At least one has
nonzero trace and hence is invertible by \cref{lem:six-skew-normal}.
Thus the corresponding summand has dimension at least six.
The only possibility is a six-dimensional skew block and a line.
The map $P_i\iota$ gives a real similarity from $B$ onto this
skew block. The block therefore lacks parity. It cannot admit
a symmetric orthogonal adjoint coefficient either, since such a
coefficient would extend by $1$ on the remaining real scalar.
This contradicts the size-six result and proves the inclusion.
By the candidate enumeration, the only positions it removes
are exactly \eqref{eq:six-missing}.

\paragraph{The three positions with $e=1$, $j=3$ and both arms of each diamond.}
For \wcode{313B|B} and \wcode{213B|B} use $B_{6,\mathrm q}$ and
$B_{6,\mathrm d}$ of \eqref{eq:ER-shared-six-witnesses}.
For \wcode{113B|B} use $B_{6,\mathrm d}+I_6$. The real shift moves
the defective zero to one, preserving every intertwining equation.
In each case \eqref{eq:ER-shared-six-full-kernel} gives $e=1$,
while $\eta_6$ gives $j=3$. The orthogonal coefficient $J$ supplies
$\UO$, and \cref{lem:small-quaternion-real-spectrum} gives $\US$.
The product $\eta_6 J$ is a real symmetric orthogonal transpose
coefficient. The matrices are not complex symmetric, as that would
make $\eta_6$ a real parity. Hence $u=v=\bothdepth$. For the
diagonalizable case the entries of $B_{6,\mathrm q}$ in
positions $(1,4)$ and $(4,1)$ have product $-(512/3833)^2$,
precluding a positive diagonal metric.
The certificates are checked by \texttt{anc/\allowbreak six\_jo.py}.

\paragraph{Eighteen patterns with a nonorthogonal witness satisfying $S^2=-I$.}
\label{sec:six-overlap-real}
We construct six positions for each $s=1,2,3$. All have $e=1$
and lie outside $\UO$. The same construction lets the symmetric
unitary witnesses for conjugation and transposition occur separately
or together.

\emph{Spectral data.}
Set
\[
 L_3=\diag(0,1,2),\quad
 L_2=\begin{pmatrix}1&\mathrm i&0\\\mathrm i&-1&0\\0&0&2\end{pmatrix},
 \quad L_1=I_3+L_2,\qquad
 v=(1+\mathrm i,1-\mathrm i,1)^{\mathsf T}.
\]
Since $v^{\mathsf T}v=1$, the matrix $Q=I_3-2vv^{\mathsf T}$ is
complex orthogonal. Also $Q'=Q+E_{13}$ has determinant $1+2\mathrm i$.
For $C=Q,Q'$ and $|\zeta|=1$ write
\[
 X+\mathrm iY=CL_s C^{-1},\qquad
 T_\zeta=\begin{pmatrix}X&\zeta Y\\-\zeta^*Y&X\end{pmatrix},
 \qquad X,Y\in M_3(\R).
\]
Conjugation by $\diag(\zeta I_3,I_3)$ carries $T_1$ to $T_\zeta$.
The subspaces of vectors $(x,\pm\mathrm i x)$ reduce $T_1$ to
$X\pm\mathrm iY$, so $T_\zeta$ is similar to $L_s\oplus L_s^*$.
The nonzero square-zero leading block of $L_2$ gives the defect at
zero for $s=2$ and at one for $s=1$. For $s=3$ the spectrum is
real semisimple. We exclude a positive diagonal metric below.

\emph{Changes of basis.}
Use $z=(3+4\mathrm i)/5$ and
\[
 \begin{gathered}
 F=\begin{pmatrix}0&I_3\\I_3&0\end{pmatrix},\qquad
 J=\begin{pmatrix}0&I_3\\-I_3&0\end{pmatrix},\qquad
 D=\diag(1,2,3),\\
 H=\diag(D,D^{-1}),\qquad P=I_6+E_{26}-E_{35}.
 \end{gathered}
\]
Let $G$ be the identity off the plane spanned by $e_1,e_4$, with
matrix $\frac15\left(\begin{smallmatrix}3&4\mathrm i\\4\mathrm i&3\end{smallmatrix}\right)$
there. The following table specifies $A=WMT_\zeta M^{-1}W^\dagger$
for every position. Its final column gives a test on the entries of
$A$ when $s=3$. A nonreal diagonal entry or a negative product of
opposite entries excludes $\QD$.
\[
\begin{array}{c|cccc|l}
 \text{Position}&C&\zeta&M&W&\text{Test for }s=3\\\hline
 \wcode{s10S|-}&Q'&z&H&I_6&a_{12}a_{21}=-32/5\\
 \wcode{s100|S}&Q&z&PH&G&\operatorname{Im}a_{22}=-4/3\\
 \wcode{s100|B}&Q&z&PH&I_6&\operatorname{Im}a_{22}=-4/3\\
 \wcode{s11S|S}&Q&z&H&G&\operatorname{Im}a_{11}=-1152/125\\
 \wcode{s11S|B}&Q&z&H&I_6&a_{14}a_{41}=-256\\
 \wcode{s13S|S}&Q&1&H&G&\operatorname{Im}a_{11}=-384/25
\end{array}
\]
The real coefficient $S=MJM^{-1}$ satisfies $S^2=-I_6$ and
$AS=SA^*$ because $T_\zeta J=JT_\zeta^*$ and $WS=SW^*$.
Indeed, $M$ is the identity on the first and fourth axes and
does not mix them with the remaining axes. On their plane $S$
is $J_0$ and $GJ_0=J_0G^*$ in the restricted coordinates.
In both choices of $M$, $S^{\mathsf T}S$ has unequal first and
second diagonal entries.

For $M=H$ a symmetric unitary conjugation coefficient is
\[
 W\diag(\zeta I_3,\zeta^* I_3)W^{\mathsf T}.
\]
This follows from the displayed blocks of $T_\zeta$ and commutation
of $H$ with the diagonal coefficient. For $C=Q$ the matrices $X,Y$
are symmetric, so $T_\zeta F=FT_\zeta^{\mathsf T}$. Both $H$ and $P$
preserve $F$ under congruence. Thus $WFW^{\mathsf T}$ gives $\VS$,
and it is real for $W=I_6$. In rows three and five $a_{12}\ne a_{21}$
by substitution, so neither matrix is complex symmetric. In the last row $T_1$ is real,
$MFM^{\mathsf T}=F$ and $G$ commutes with $F$, so $AF=FA^\dagger$
and $A\in\JS$.

\emph{Exclusion certificates.}
For a target $B$ let
\[
 K(A,B)=A\otimes I_6-I_6\otimes B^{\mathsf T},\qquad
 N(A,B)=\begin{pmatrix}K(A,B)\\K(A^\dagger,B^\dagger)\end{pmatrix}.
\]
Write $[Z]_{\R}$ for the vertical stack of the real and imaginary
parts of $Z$. Row reduction gives
$\operatorname{rank}[K(A,A^*)]_{\R}=35$ in all six rows for
$s=2,3$. The complete real coefficient space is consequently
$\R S$. It contains neither an involution nor an orthogonal
matrix. This gives $e=1$ and excludes $\UO$.

The following additional matrices have column rank $36$ for
both $s=2,3$. The certificates may all be reproduced modulo $101$,
taking $\mathrm i\mapsto10$ on complex matrices after forming
adjoints and separating any real equations. The known kernel vector
$S$ supplies the matching upper bound in the rank-$35$ calculation.
\[
 \begin{array}{c|c|c}
 \text{Rows of the table}&\text{Matrix of rank }36&\text{Excluded class}\\\hline
 1&N(A,A^{\mathsf T})&\VT\\
 2,3&N(A,A^*)&\UA\\
 2,4,6&[N(A,A^{\mathsf T})]_{\R}&\VO\\
 4,5&[N(A,A^\dagger)]_{\R}&\JO
 \end{array}
\]
The unitary product rules of \cref{sec:intertwiner-comparison}
now give $j=0$ in the first three rows and $j=1$ in rows four
and five. The shift from $s=2$ to $s=1$ leaves every coefficient
equation unchanged. This verifies all eighteen positions.

\paragraph{Fifteen changes of basis with $e=1$.}
Let $B$ be $I_6+B_{6,\mathrm d},B_{6,\mathrm d},B_{6,\mathrm q}$
in order of $s=1,2,3$, using \eqref{eq:ER-shared-six-witnesses}.
Write $T[B]=TBT^{-1}$. Define
\[
 \begin{aligned}
 R&=I_6+E_{26},&D&=I_6+E_{11}+E_{44},\\
 P&=I_6+\tfrac{2}{15}(E_{11}+E_{44})+
              \tfrac{8}{15}(E_{14}+E_{41}),&
 U&=I_6-\tfrac25(E_{11}+E_{44})+
              \tfrac{4\mathrm i}5(E_{14}+E_{41}).
 \end{aligned}
\]
For $A=T[B]$ the following table gives the full code and ranks of
the matched systems defined in \cref{sec:six-overlap-real}.
The first and last ranks are over $\C$ and the middle one over $\R$.
\[
 \begin{array}{c|c|ccc|c}
 T&\text{Position}&N(A,A^\dagger)&[N(A,A^\dagger)]_{\R}&N(A,A^*)&
 \text{Pair for }s=3\\\hline
 R&\wcode{s100|-}&36&36&36&12\\
 D&\wcode{s10B|-}&36&36&34&14\\
 PU&\wcode{s110|-}&35&36&36&12\\
 U&\wcode{s11B|S}&34&36&34&12\\
 P&\wcode{s130|-}&35&35&36&14
 \end{array}
\]
The last column gives indices $ij$ for which $a_{ij}a_{ji}$
is nonreal for $12$ or negative for $14$, excluding $\QD$.
At $s=1,2$ the Jordan type follows by similarity.

To verify the symmetry digits let $J=\mathfrak J_3$ and
$\eta=\diag(I_3,-I_3)$. The real conjugation line of $B$ is
$\R J$ by \eqref{eq:ER-shared-six-full-kernel}. The matrices
$D,U$ preserve $J$ as a conjugation coefficient, since
$DJ=JD$ and $UJ=JU^*$. The raw real system
$[K(A,A^*)]_{\R}$ has rank $35$ in all rows.
For $R,P,PU$ the remaining real similarity transports $J$
to a real coefficient of square $-I$. Thus $e=1$ in every row.
For $D,U$ we have $\UO$ and hence $\US$ by
\cref{lem:small-quaternion-real-spectrum}. The other three
rows have no unitary conjugation coefficient by the last rank.

The relation $P^{\mathsf T}\eta P=\eta$ preserves the symmetric
orthogonal adjoint form for $P[B]$. For $U[B]$ and $(PU)[B]$
the Hermitian involution $U\eta U^\dagger$ works, because
$P$ and $U$ commute. The real matched ranks exclude $\JO$
in these two rows. For $R,D$ the first rank excludes $\mathcal J$.
The two product rules now fix $v$ using $\VT=\VS$ through seven.
For reproducibility the ranks follow by exact row reduction,
or by the same reduction modulo $101$ for the nonzero minors.
The exhibited coefficients give the required nontrivial kernels.
Whenever the rank is $34$, the matched commutant contains both the identity
and a nonscalar unitary, obtained by composing antiunitaries of
opposite squares. Multiplying by a unitary intertwiner gives
two independent kernel vectors for each nonzero matched space.
This also explains why that rank is smaller than $35$.

\paragraph{Four matrices with a positive diagonal metric and no orthogonal parity.}
Use $E=I_2$, $F=\left(\begin{smallmatrix}0&1\\1&0\end{smallmatrix}\right)$,
$Z=\diag(1,-1)$, $J_0=ZF$ and $\Omega=I_3\otimes J_0$.
For $\wcode{420B|-}$ use the diagonal similarity of
\cref{prop:gi-rub}. To obtain the other three codes put
\[
 \begin{gathered}
 C=E+J_0+\mathrm i(Z+F),\quad
 H_0=\begin{pmatrix} E&C&C\\C^\dagger&2E&0\\C^\dagger&0&E\end{pmatrix},
 \qquad D=\diag(2,1,1/2)\otimes E,\\
 O=\begin{pmatrix}0&0&P\\0&Q&0\\\epsilon P^{\mathsf T}&0&0\end{pmatrix},
 \qquad A=D^{-1}(H_0+OH_0O^{\mathsf T})D.
 \end{gathered}
\]
The choices $(P,Q,\epsilon)=(F,Z,1),(E,J_0,-1)$ give respectively
$A_+,A_-$. Also set $A'=UA_+U^\dagger$ for
$U=\diag(\mathrm i,-\mathrm i,1,1,1,1)$. Each $O$ is orthogonal,
$O^{\mathsf T}=\epsilon O$ and $ODO^{\mathsf T}=D^{-1}$.
Consequently $O$ commutes with the Hermitian matrix $H_0+OH_0O^{\mathsf T}$ and $AO=OA^\dagger$. Thus all three have a unitary
adjoint coefficient, using $UOU^\dagger$ for $A'$.
They are non-Hermitian with positive diagonal metric $D^2$.

For all four matrices $A\Omega=\Omega A^*$, so $u=\bothdepth$
by \cref{lem:small-quaternion-real-spectrum}. Real diagonal
similarity transfers the Hermitian parity of
\cref{thm:ER-H-seven-collapse} back to each matrix.
Direct row reduction gives
\[
 \begin{array}{c|c|rr}
 \text{Representative}&\text{Position}&
 \rank_{\R}[N(A,A^*)]_{\R}&\rank_{\R}[N(A,A^\dagger)]_{\R}\\\hline
 \text{\cref{prop:gi-rub}}&\wcode{420B|-}&35&36\\
 A'&\wcode{421B|S}&35&36\\
 A_-&\wcode{422B|B}&35&35\\
 A_+&\wcode{423B|B}&35&35
 \end{array}
\]
The first kernel is precisely $\R\Omega$ and excludes $\PTO$.
In the last two rows the second kernel is $\R O$, skew for $A_-$
and symmetric for $A_+$. This proves the exact $j$ values.
The unitary and orthogonal product rules give the transpose
digits. Complex symmetry is excluded by $\QD\cap\CSym=\RSym$.

\paragraph{Five positions outside both \texorpdfstring{$\mathcal J$}{J} and
\texorpdfstring{$\US$}{the symmetric antiunitary class}.}
\label{sec:six-gap-single}
By \cref{prop:quaternion-adjoint-through-five} these positions
require size at least six. In all nine constructions below,
$\UA$ and failure of $\mathcal J$ imply $v=\varnothing$ by
\eqref{eq:UA-J-UET-intersection}. For $\wcode{010O|-}$ use
$K_6$ of \eqref{eq:general-K6}, and for $\wcode{0001|-}$ use
$D K_6 D^\dagger$ with $D=\diag(1,\mathrm i,1,1,1,1)$ as in
\cref{sec:six-antiunitary-variants}. We give a rational alternative
for $\wcode{020O|-}$ that also supplies the two remaining positions.

Write $J_0=\left(\begin{smallmatrix}0&1\\-1&0\end{smallmatrix}\right)$,
$F=\left(\begin{smallmatrix}0&1\\1&0\end{smallmatrix}\right)$,
$\Omega=J_0\otimes I_3$ and $F_6=F\otimes I_3$. With $E_{ab}$ the
size-three matrix units, put
\[
 L=E_{12},\qquad N=L+2E_{23},\qquad W=I_6+J_0\otimes L,\qquad
 A=W\diag(N+\mathrm i I_3,N-\mathrm i I_3)W^{-1}.
\]
Since $W$ is real and commutes with $\Omega$, both $\Omega$ and
$\mathcal P_0=WF_6W^{-1}$ are real conjugation coefficients for $A$.
Here $\Omega^2=-I_6$, $\mathcal P_0^2=I_6$ and $\mathcal P_0\Omega=-\Omega \mathcal P_0$.
The eigenvalues are $\pm\mathrm i$. Direct multiplication gives
$\tr([A,A^\dagger]^3)=984$. Passing to $A^\dagger$ negates this
trace, excluding $\mathcal J$.

Every commuting unitary preserves the two generalized eigenspaces
and is scalar on each. Indeed its restriction is unitary and, in
the corresponding chain basis, a polynomial in the single-block
nilpotent $N$, hence has only one eigenvalue. The two spaces are
not orthogonal, since the upper right block of $W^{\mathsf T}W$
is $L-L^{\mathsf T}\ne0$. The scalars must therefore agree.
Consequently the only unitary conjugation coefficients are phase
multiples of $\Omega$. All are skew, which excludes $\US$ and
$\PTO$, proving $\wcode{020O|-}$.

For $h=0,2$ define
\[
 \begin{aligned}
 S_h&=\mathcal P_0+h\Omega,&
 D_h&=\tfrac14(S_hS_h^{\mathsf T}-S_h^{\mathsf T}S_h),\\
 V_h&=(I_6+\mathrm iD_h)(I_6-\mathrm iD_h)^{-1},&
 A_h&=V_h A V_h^\dagger .
 \end{aligned}
\]
The identity $S_h^2=(1-h^2)I_6$ gives $D_h S_h=-S_h D_h$.
Thus $V_h$ is symmetric unitary and $V_h S_h V_h^{\mathsf T}=S_h$,
so $S_h$ remains a real conjugation coefficient. The unique
unitary coefficient up to phase is $R_h=V_h\Omega V_h^{\mathsf T}$.
Its $(3,6)$ entry is $1$, whereas the $(1,2)$ entries are
$4\mathrm i/9$ and $(32+36\mathrm i)/121$, respectively.
Hence neither coefficient is real up to phase, giving $u=1$.
At $h=0$, $S_0^2=I_6$ proves $\wcode{0201|-}$.

At $h=2$ we have $S_2^2=-3I_6$. To exclude any real parity, pull
a hypothetical one back through $V_2 W$. Disjoint spectra of the
two diagonal blocks and the single Jordan chain for $N$ give
\[
 \mathcal P=V_2 W\begin{pmatrix}0&f(N)\\g(N)&0\end{pmatrix}W^{-1}V_2^{\mathsf T}
\]
for complex polynomials $f,g$ of degree at most two. Write
$a=f(0)$ and $b=g(0)$. Three entries are
\[
 \mathcal P_{36}=a,\qquad \mathcal P_{63}=b,\qquad
 121\mathcal P_{12}=(105-18\mathrm i)a+(73-54\mathrm i)b.
\]
Reality forces $a,b\in\R$ and $a=-3b$, whereas the square of
the pulled-back antilinear map requires $ab^*=1$.
This contradiction proves $\wcode{0101|-}$.

\paragraph{Four simultaneous antiunitary positions outside
\texorpdfstring{$\mathcal J$}{J} with nonorthogonal parity.}
\label{sec:six-gap-double}
Keep $\Omega,F$ as above and put
\[
 \begin{gathered}
 T=\begin{pmatrix}0&2&0\\1/2&0&0\\0&0&1\end{pmatrix},\qquad
 B_{d,t}=\begin{pmatrix}
 t&2&2(1+\mathrm i)\\
 1/2&t&1+\mathrm i\\
 0&0&d+t
 \end{pmatrix},\\
 U=\tfrac15\bigl(I_2\otimes\diag(3,3,5)
       +\mathrm i F\otimes\diag(4,-4,0)\bigr),\qquad
 C_{d,t}=U\diag(B_{d,t},B_{d,t}^*)U^\dagger .
 \end{gathered}
\]
The matrix $U$ is symmetric unitary. The four choices give
\[
\begin{array}{c|cccc}
 (d,t)&(1,\mathrm i)&(1,0)&(1,-1)&(2,0)\\ \hline
 C_{d,t}&\wcode{020B|-}&\wcode{120B|-}&\wcode{220B|-}&\wcode{320B|-}
\end{array}
\]
Indeed $B_{d,t}$ has eigenvalues $t-1,t+1,t+d$.
When $d=1$, the upper two entries of the last column form
a nonzero eigenvector at $t+1$ for the leading block, giving
a chain of length two. In the two real defective cases this
chain lies at $1$ and $0$, respectively. For $d=2$ all three
eigenvalues are distinct and real. The entries
$(C_{2,0})_{13}=6(1+\mathrm i)/5$ and $(C_{2,0})_{31}=0$
exclude $\QD$. This gives the four spectral digits.

Writing $B=B_{d,t}$, we obtain
$\det[B,B^\dagger]=90$ for $d=1$ and $405/2$ for $d=2$.
The commutator has trace zero, so the trace of its cube equals
three times its determinant. Its conjugate contributes the same
amount. Consequently $\tr([C_{d,t},C_{d,t}^\dagger]^3)\ne0$,
excluding $\mathcal J$. The determinant also excludes a reducing
line for $B$, hence $B$ is unitarily irreducible in size three.

The direct sum before conjugation by $U$ admits $F_6,\Omega$ and
$\mathcal P=F\otimes T$ as conjugation coefficients, since $TB=BT$.
Under unitary congruence by $U$, $F_6$ stays symmetric unitary,
while $\Omega$ and $\mathcal P$ are unchanged. This follows because both
commute with the real part of $U$ and anticommute with its imaginary
part. Thus $u=\bothdepth$, and $\mathcal P^2=I_6$ gives a real parity.

It remains to rule out $\PTO$. Set $z=(1+\mathrm i)/\sqrt2$,
$D=\diag(z,z,1)$ and $M=D^\dagger(B-tI_3)D$. Then $M$ is real,
unitarily irreducible, and has real spectrum. In the basis given by
$U\diag(D,D^*)$ the matrix is
$\diag(M+tI_3,M+t^*I_3)$. Every unitary conjugation coefficient
in this basis is of the form $C\otimes I_3$. Indeed, for real $t$
each block commutes with both $M$ and $M^{\mathsf T}$ by the matched
equations, hence is scalar. For $t=\mathrm i$ the diagonal blocks
vanish by disjoint spectra and the same argument applies to the
off-diagonal blocks.

A candidate for orthogonal parity must therefore have
$C=\left(\begin{smallmatrix}a&b\\b&c\end{smallmatrix}\right)$
symmetric unitary. Returning to the original basis by congruence,
the principal block on indices $(3,6)$ is $C$, so $a,b,c$ must be
real. The two principal blocks on $(1,4)$ and $(2,5)$ are
\[
 (\alpha I_2\pm\mathrm i\beta F)
 \begin{pmatrix}\mathrm i a&b\\ b&-\mathrm i c\end{pmatrix}
 (\alpha I_2\pm\mathrm i\beta F),\qquad
 \alpha=3/5,\quad\beta=4/5 .
\]
The imaginary parts of the first diagonal entries differ by
$4\alpha\beta b$, forcing $b=0$. The two diagonal conditions then
give $\alpha^2a+\beta^2c=\beta^2a+\alpha^2c=0$. Since
$\alpha^2\ne\beta^2$, this gives $a=c=0$, impossible for a unitary
$C$. Thus $e=2$ throughout. The nine examples and their exact
membership tests are collected in \texttt{anc/\allowbreak six\_gap.py}.

\paragraph{Sharpness of all nine exclusions.}
Take a six-dimensional representative with the same $s,e,u,v$
as the desired entry of \eqref{eq:six-missing} and with $j=3$.
For the three columns these are, respectively, $P[B]$ above,
the last row of \cref{sec:six-overlap-real}, and the matrices $B$ used in the fifteen changes of basis. Adjoin the block
\[
 100I_2+\mathrm i\begin{pmatrix}0&2\\-1&0\end{pmatrix}
 \qquad\text{of code }\wcode{432B|B}.
\]
Its eigenvalues $100\pm\sqrt2$ are disjoint from the six-dimensional
spectra. Thus every intertwiner splits by the Sylvester equation.
The second block forces $j=2$ and preserves the other four digits.
In particular no real parity can exist on the sum, since it would
restrict to one on the original block. This proves the minimum
eight in all nine cases and shows that \eqref{eq:six-joint-obstruction}
fails in every larger size by \cref{sec:witness-extension-rule}.

All $187+6+49=242$ realized positions at six persist at seven.
The obstruction excludes the other nine there, and the candidate
lists agree. This completes the proof.
\end{proof}

\paragraph{Exact verification.}
The file \texttt{anc/\allowbreak size\_six\_catalogue.csv}
lists all $251$ decisions, the minimum size of each position and
the real and imaginary parts of a size-six witness for each of the
$242$ realized codes. The entries are rational and listed in row
order. The script \texttt{anc/\allowbreak size\_six\_catalogue.py} reconstructs both
candidate sets, checks spectral separation for inherited examples,
reclassifies the additional $49$ representatives from their entries
and compares the interior words with \cref{tab:six-full-codes}.
It checks the nine size-eight constructions by their disjoint blocks.
The necessity arguments are the two lemmas and the size-seven
reduction above.
\FloatBarrier

\subsection{Exact patterns at sizes eight and nine}
\label{sec:full-eight-classification}
At eight two changes occur together. The transpose test can separate
$\VT$ from $\VS$, and Hermitian matrices can belong to $\EE$ without
a real parity. The pair tables allow both changes, but a positive
diagonal metric still restricts how they can occur in a single matrix.

\begin{theorem}[The thirteen exceptions at eight]
\label{thm:full-eight-453}
Of the $456+10=466$ candidates in \cref{cor:three-better-bounds},
exactly thirteen fail at size eight. Twelve have
\begin{equation}
 \begin{gathered}
 s=4,\qquad e=1,\qquad j\in\{2,3\},\\
 (u,v)\in\{(0,\varnothing),(1,\sqdepth),(\cirdepth,\bothdepth),
   (\sqdepth,1),(\sqdepth,\sqdepth),(\bothdepth,\bothdepth)\}.
 \end{gathered}
 \label{eq:eight-twelve}
\end{equation}
The thirteenth is \wcode{4111|B}. At nine the sole addition is
\wcode{413S|S}. Thus the exact counts are
\[
 \boxed{N_{21}(8)=443+10=453,\qquad N_{21}(9)=444+10=454.}
\]
Outside $\GG$ both sizes have $v=\varnothing,\sqdepth,\bothdepth,3$
in $\CC\setminus\GG$, and all six transpose depths outside $\CC$.
The interior list is given in \cref{tab:eight-full-codes}.
\end{theorem}

\paragraph{Proof strategy.}
We first prove the exclusions, including the precise change at nine.
Of the $453$ exact codes at eight, $242$ persist from seven
and nine more are supplied by \eqref{eq:six-missing}. The remaining
$202$ will be constructed in four groups. Their sizes and spectral
depths are recorded below so that the constructions can be read
independently.

\begin{center}\small
\begin{tabular}{@{}lrrrrrrrrr@{}}
\toprule
 &\multicolumn{7}{c}{Inside $\GG$, by $s$}&Outside&Total\\
\cmidrule(lr){2-8}
Source & 0&1&2&3&4&5&6&$\GG$&\\\midrule
Sizes six and seven &71&44&44&44&28&2&1&8&242\\
Nine disjoint sums &0&3&3&3&0&0&0&0&9\\
Antiunitary gap &0&24&24&24&0&0&0&0&72\\
Transpose gap &21&21&21&21&0&0&0&2&86\\
First diagonal constructions &0&0&0&0&33&0&0&0&33\\
Further diagonal and Hermitian cases &0&0&0&0&10&1&0&0&11\\\midrule
Total &92&92&92&92&71&3&1&10&453\\
\bottomrule
\end{tabular}
\end{center}

\begin{lemma}[A real orthogonal adjoint coefficient in the diagonal-metric gap]
\label{lem:eight-jo}
Suppose $s=4$, $e=1$ and $A\in\JO$. Then $n\geq9$.
At nine the only possibility is \wcode{413S|S}, and it occurs.
\end{lemma}
\begin{proof}
\emph{The real commutant.}
Write $H=DAD^{-1}=X+\mathrm iY$ with $D>0$ real diagonal and
$H$ Hermitian. Real similarity preserves $\EE$ and $\PP$.
Thus $T=X+Y$ is in $\VT\setminus\VS$ by
\cref{prop:Hermitian-transpose-bridge}. In particular $n\geq8$.
By \cref{lem:gi-uv-eight}, at eight $T$ is unitarily irreducible,
and at nine it has an irreducible block of size eight and a line.
The two reducing spaces in the latter case are invariant under
conjugation by reality and uniqueness. We can therefore use a
real orthonormal basis adapted to them. They reduce $H$ as well,
since $X,Y$ are the symmetric and skew parts of $T$.

For a real orthogonal $O$ with $AO=OA^\dagger$, set $C=DOD$.
Then $HC=CH$, so reality gives commutation with $X,Y$ and hence
with both $T,T^{\mathsf T}$. The matched commutant is scalar
on each of the inequivalent irreducible blocks. In particular
$C$ is real symmetric and so is $O$. Orthogonality gives
\[
                C D^{-2} C=D^2 .
\]
At eight, $C=aI$ forces $D^2=|a|I$, contradicting $s=4$.

\emph{The exceptional plane at nine.}
Let $q$ be a real unit vector on the line. Write $C=aI$ on
$q^\perp$ and $Cq=bq$, with $ab\ne0$. For $w$ orthogonal to
$F=\operatorname{span}\{q,D^2q\}$, both $w$ and $D^2w$ are in
$q^\perp$. Consequently
\[
 aD^{-2}w=C^{-1}D^2w=a^{-1}D^2w,\qquad
 Dw=\sqrt{|a|}\,w .
\]
If $F$ were a line, $D$ would commute with $H$, again impossible.
Thus $F$ is a reducing plane for $D$ and $O$. Choose a real unit
$x\in F\cap q^\perp$. A unitary on $q^\perp$ fixing $x$ can
make the Hermitian restriction of $H$ real in a real basis
starting with $x$. Indeed, choose eigenvector phases so the
coordinates of $x$ in an eigenbasis are real, then use a real
orthogonal change taking that coordinate vector to the first
basis vector. Extend the unitary by fixing $q$. It commutes with
$D,O$, since these are scalar on $F^\perp$ and it fixes $F$
pointwise. Thus in the resulting basis $A$ is real and $O$ still
real symmetric. Conjugation gives $\US$, and $O$ now implements
transpose, giving $\VS$. Both memberships persist on returning
to the original basis by unitary congruence of the coefficients.

To exclude $\UO$, suppose $S$ were a real orthogonal conjugation
coefficient. Then $B=DSD^{-1}$ is real and $HB=BH^*$. Thus
$TB=BT^{\mathsf T}$ and $T^{\mathsf T}B=BT$. On the irreducible
block the matched space is one-dimensional. Its real orthogonal
generator $\Omega$ is obtained by polar decomposition and is
skew since a symmetric generator would give $T\in\VS$.
Hence $B=c\Omega\oplus d$ for real $c,d$. Similarity to $S$
forces $|c|=|d|=1$. Thus $B$ is orthogonal and $S$ commutes
with $D^2$, so $B=S$ commutes with $D$. Its only real eigenline
is $\R q$, forcing $Dq\in\R q$, a contradiction. Finally $\VO$
together with $\JO$ would give $\UO$ by multiplying the two real
coefficients. This proves the necessary digits $j=3$,
$u=v=\sqdepth$.

\emph{Attainment.}
Take $H_8$ from \cref{ex:ER-H-eight} with $\epsilon=1$. In the
standard real basis of dimension nine take
\[
 x=(e_1+e_9)/\sqrt2,\quad q=(e_1-e_9)/\sqrt2,\quad
 D=\diag(\sqrt2,I_7,1/\sqrt2),\qquad O=I-2qq^{\mathsf T}.
\]
Represent $H_8\oplus100$ in the ordered frame
$(x,e_2,\ldots,e_8,q)$ to define $H$, and set $A=D^{-1}HD$.
The extra eigenvalue is disjoint by the row sum bound. Real
similarity and disjointness give $e=1$. Since $O$ swaps $e_1,e_9$,
$DOD=O$ commutes with $H$, so $A\in\JS$. The matrix $D^2$
mixes $q$ and $x$ and cannot commute with $H$. Hence $s=4$,
completing the construction.
\end{proof}

\begin{lemma}[The transpose exception has minimum sixteen]
\label{lem:eight-sixteen}
The minimum size of \wcode{4111|B} is $16$.
\end{lemma}
\begin{proof}
\emph{Two estimates on the same skew part.}
Let $A$ have this code and retain $H=DAD^{-1}$ and $T=X+Y$
from the preceding proof. Fix a real orthogonal transpose
coefficient $V$. The equation $AV=VA^{\mathsf T}$ gives
\[
 C=DVD,\qquad HC=CH^*,\qquad
 TC=CT^{\mathsf T},\qquad T^{\mathsf T}C=CT.
\]
The last two equations follow by separating real and imaginary
parts. Assuming $n<16$, we show that
\begin{equation}
 8\ \leq\ \rank(C-C^{\mathsf T})
   =\rank(V-V^{\mathsf T})\ \leq\ n-8 .
 \label{eq:eight-ranks}
\end{equation}

For the lower bound use $T\in\VT\setminus\VS$.
In an orthogonal sum of unitarily irreducible matrices, transpose
pairs inequivalent classes with equal multiplicities, or fixes a
class, as in \cref{lem:gi-uv-eight}. A pair admits a symmetric
exchange coefficient. On a fixed irreducible class the unitary
transpose coefficient $W$ is unique up to phase and
$W^{\mathsf T}=\pm W$ by transposing the equation twice.
Two copies of a skew class admit the symmetric coefficient
$\left(\begin{smallmatrix}0&W\\-W&0\end{smallmatrix}\right)$.
Consequently some skew class of dimension $d\geq8$ occurs with
odd multiplicity $m$, by \cref{prop:diamond-V}. In the reducing
basis the coefficient $C$ transforms by unitary congruence, which
preserves the rank of its skew part. Its block there is
$B\otimes W$ with $B$ invertible, since matched intertwiners
between inequivalent irreducibles vanish and the fixed class
has a one-dimensional matched space on each copy. Its skew
part before division by two is $(B+B^{\mathsf T})\otimes W$.
An invertible matrix of odd size cannot be skew, so this gives
rank at least $d$. The middle equality follows from $D=D^{\mathsf T}$.

For the upper bound it suffices to consider $n<16$. Now decompose
$A$ itself. Conjugate pairs admit an antiunitary involution by
exchange. On a fixed irreducible class the square of a commuting
antiunitary is scalar and hence $\pm I$, as in
\cref{lem:gi-uv-eight}. Since $A\in\UA\setminus\US$, a fixed
class of negative square must occur. Its dimension $k$ is at least
eight by real spectrum and \cref{prop:real-spectrum-unitary-square-gap}.
It occurs once and is the only summand of that size. Since
$A\in\VS$, transpose fixes this class and a symmetric unitary
coefficient exists on it. Every unitary transpose coefficient
is therefore symmetric there by uniqueness. In the reducing
basis, $V$ has zero skew part on this block and no off-diagonal
terms joining it to the others. This gives rank at most
$n-k\leq n-8$, contradicting the lower bound for $n<16$.

\emph{Attainment.}
Take the disjoint sum of \wmat{513B|B} in \cref{ex:ER-H-eight}
at $\epsilon=1$ and $10000I_8+\wmat{4211|B}$ from
\cref{tab:eight-qd-projection} below. The row sum bounds separate
their spectra. Both blocks have positive diagonal metrics, and
the second is non-Hermitian. The first rules out real parity.
The second excludes a real orthogonal adjoint coefficient and
both special antiunitary coefficients. Both transpose tests
hold on both blocks. Spectral separation forces the corresponding
intertwiners to respect the two blocks, so these give the exact
digits of \wcode{4111|B}.
\end{proof}

\paragraph{Constructing the remaining positions.}
We use the full codes as identifiers throughout. In the following
families a variable $s$ stands for each of the stated spectral depths.
Ranks reduced modulo a prime are lower bounds on the exact ranks.
The supplied coefficients certify the complementary upper bounds.

\paragraph{Real spectrum and the antiunitary gap at size eight.}
\label{sec:eight-u-real}
For $s=1,2,3$ every candidate with $u=1$ or $u=\cirdepth$
occurs. We give $24$ positions at each spectral depth, using two
families with a common orthogonal conjugation coefficient. A final
unitary change of basis lets us retain or lose the real witnesses
independently of the unitary equivalences.

\emph{Building blocks.}
Put
\[
 \begin{gathered}
 J_0=\begin{pmatrix}0&1\\-1&0\end{pmatrix},\qquad
 F_0=\begin{pmatrix}0&1\\1&0\end{pmatrix},\qquad
 Z_0=\diag(1,-1),\\
 J=I_2\otimes J_0,\quad Z=I_2\otimes Z_0,\quad
 U=\diag(1,\mathrm i,1,\mathrm i),\quad \Omega=I_2\otimes J,\\
 O_2=J_0\otimes I_4,\quad O_3=F_0\otimes Z,\qquad
 S_\pm=\begin{pmatrix}0&2I_4\\\pm I_4/2&0\end{pmatrix}.
 \end{gathered}
\]
Our two families are indexed by the sign in $S_\pm^2=\pm I_8$.
Write their matrices as $B^\pm_{t,h}$ with $t=2,3$ and
$h=0,2,3$. The index $h$ chooses the adjoint coefficient before
a unitary change of basis, with $h=0$ indicating its absence.

\emph{The positive square.}
Take $v=(1+\mathrm i,1-\mathrm i,1,1)^{\mathsf T}$ and set
\[
 \begin{gathered}
 Q=I_4-vv^{\mathsf T},\qquad Q_0=Q+E_{13},\qquad Q_2=Q_3=Q,\\
 L_2=\begin{pmatrix}1&\mathrm i\\\mathrm i&-1\end{pmatrix}
             \oplus\diag(1,2),\qquad L_3=\diag(0,1,2,3).
 \end{gathered}
\]
Here $v^{\mathsf T}v=2$, so $Q^{-1}=Q$, and $\det Q_0=\mathrm i$. Put $W=Q_h L_tQ_h^{-1}$
and, only for $h=3$, replace $W$ by $UWU^\dagger$. Define
\[
 M=\tfrac12(W-JW^*J),\qquad N=-\mathrm i(W-M)J,\qquad
 B^+_{t,h}=\begin{pmatrix}M&2N\\N^*/2&M^*\end{pmatrix}.
\]
Both $M$ and $N$ satisfy $XJ=JX^*$. On the complementary
subspaces of vectors $(2x,\mp\mathrm iJx)$, the induced matrices
are $M\mp\mathrm iNJ$, respectively $W$ and $-JW^*J$.
Thus the Jordan structure is that of $L_t\oplus L_t^*$.

\emph{The negative square.}
Write $\Phi(X)=(I+X)(I-X)^{-1}$ when $I-X$ is invertible. Define
\[
 \begin{aligned}
 R(a,B)&=\Phi\left(\tfrac13
 \begin{pmatrix}aJ_0&B\\-B^{\mathsf T}&aJ_0\end{pmatrix}\right),\\
 R_1&=R(1,I_2+\mathrm i Z_0),&
 R_2&=R(2,\mathrm iF_0+\mathrm iZ_0+J_0).
 \end{aligned}
\]
For $h=0$ only, replace $R_1$ by
$(I_4+E_{12}^{(2)}\otimes J_0)R_1$, where $E_{12}^{(2)}$
is the two-dimensional matrix unit. Now put
\[
 \begin{gathered}
 D_2=\begin{pmatrix}I_2&\mathrm i Z_0\\\mathrm i Z_0&-I_2\end{pmatrix},
 \qquad D_3=\diag(0,0,1,1),\\
 M=R_1D_tR_1^{-1},\qquad N=R_2\diag(2,2,3,3)R_2^{-1}.
 \end{gathered}
\]
For $h=3$ only, replace $(M,N)$ by $(UMU^\dagger,UNU^\dagger)$.
Use
\[
 K_0=\begin{pmatrix}2I_4&2I_4\\J&-J\end{pmatrix},\qquad
 B^-_{t,h}=K_0(M\oplus N)K_0^{-1}.
\]
Since $D_2^2=0\ne D_2$, both families give a defect of index two
only at zero for $t=2$. Both are diagonalizable with real spectrum for $t=3$.

\emph{Common symmetries.}
For $B=B^\pm_{t,h}$ direct block multiplication gives
\[
 B\Omega=\Omega B^*,\qquad BS_\pm=S_\pm B^*,\qquad
 BO_h=O_h B^\dagger\quad(h=2,3).
\]
The joint commutant of $B,B^\dagger$ is scalar in every case,
and for $h=0$ there is no unitary adjoint witness. Here are
small reproducible rank certificates. Write
\[
 K(B,C)=B\otimes I_8-I_8\otimes C^{\mathsf T},\qquad
 N(B,C)=\begin{pmatrix}K(B,C)\\K(B^\dagger,C^\dagger)\end{pmatrix}.
\]
For either sign and either $t$, the ranks of $N(B,B)$ for
$h=0,2,3$ are $(63,63,63)$, and $N(B,B^\dagger)$ for $h=0$
has rank $64$. These ranks are obtained modulo $65537$, with
$\mathrm i\mapsto256$ after taking adjoints. The identity in
the commutant gives the matching upper bound $63$. Hence the
unitary conjugation coefficient is unique up to phase, and its
skew symmetry excludes $\US$. If $h=0$, the product rule excludes
$\VT$. If $h=2,3$, both $O_h$ and the symmetric unitary transpose
coefficient $O_h\Omega$ are unique up to phase as well.

\emph{Unitary changes of basis.}
Let $z=(3+4\mathrm i)/5$, let $D_a$ multiply the $a$th axis by $z$,
and let $V_{ab}$ act by
$\frac15\left(\begin{smallmatrix}3&4\mathrm i\\4\mathrm i&3\end{smallmatrix}\right)$
on axes $a,b$, fixing the remaining axes. For a unitary $4\times4$
matrix $R$ write $\Delta(R)=R\oplus R^*$. Thus $V_{ab}$ acts
in size four inside $\Delta$ and size eight elsewhere. We also use
\[
 \begin{gathered}
 Y=E_{11}+E_{17}+E_{71},\qquad X=Y+\Omega Y\Omega,\qquad
 C_0=\Phi(\mathrm iX),\\
 C_h=\Phi\bigl(\mathrm i(X+O_hXO_h^{\mathsf T})\bigr)
       \quad(h=2,3),\\
 F=\Omega O_2,\qquad V_*=\tfrac12(I_8+F)+\tfrac{\mathrm i}2(I_8-F).
 \end{gathered}
\]
All arguments of $\Phi$ here are skew-Hermitian. Also $F$ is a
real symmetric involution, so $V_*$ is unitary.

For a displayed position choose $t=\max(s,2)$ and set
\[
 A=V B^\pm_{t,h}V^\dagger+\delta_{s1} I_8,\qquad
 \text{sign }-\text{ for }e=1,\quad
 \text{sign }+\text{ for }e=0,2.
\]
The table uses $r=1,2$ in the five rows containing $r$.
\[
\begin{array}{c|c|l@{\qquad}c|c|l}
 \text{Position}&h& V &\text{Position}&h&V\\\hline
 \wcode{s001|-}&0&D_1&
 \wcode{s20O|-}&0&I_8\\
 \wcode{s011|S}&2&D_1&
 \wcode{s21O|S}&2&\Delta(V_{12})\\
 \wcode{s011|B}&2&D_1D_6^\dagger&
 \wcode{s22O|B}&2&I_8\\
 \wcode{s021|S}&2&V_{13}V_{57}&
 \wcode{s23O|B}&3&I_8\\
 \wcode{s031|S}&3&V_{15}&&&\\[2pt]\hline
 \wcode{sr01|-}&0&\Delta(\diag(z,1,1,1))&
 \wcode{s10O|-}&0&C_0\\
 \wcode{sr11|S}&2&\Delta(\diag(z,1,1,1))&
 \wcode{s11O|S}&2&C_0\\
 \wcode{sr11|B}&2&\Delta(\diag(z,z,1,1))&
 \wcode{s12O|B}&2&C_2\\
 \wcode{sr21|S}&2&\Delta(\diag(\mathrm i,1,1,1))&
 \wcode{s13O|B}&3&C_3\\
 \wcode{sr31|S}&3&\Delta(V_{14})&
 \wcode{s12O|3}&2&V_*
\end{array}
\]

\emph{Verification of the positions.}
At $s=3$ every row has $\operatorname{Im}a_{11}\ne0$, so that
$\QD$ is excluded. At $s=1$ the shift moves the defect to one.
For the last three slots the only possible coefficients, up to
phase and with the adjoint and transpose columns omitted at $h=0$,
are
\[
 O'=VO_hV^\dagger,\qquad T'=V\Omega V^{\mathsf T},\qquad
 F'=V O_h\Omega V^{\mathsf T}.
\]
For each of these matrices $R$, take its first nonzero entry $c$ in
row order. Its line contains a real orthogonal coefficient exactly
when $c^*R=cR^*$. Applying this entry test to the three displayed
products gives precisely $j\geq2$, $u=\cirdepth$, and
$v\in\{\bothdepth,3\}$, respectively, in the table.
Symmetry or skew symmetry of $O'$ distinguishes $j=3$ from $j=2$.
Checking off-diagonal entries and comparing diagonal entries of
$F'$ shows that it is scalar only for $V_*$. There
$V_*^2=F=O_2\Omega$. This gives the only $v=3$ row.

Finally, let $K_{\R}(A,A^*)$ stack the real and imaginary parts of
$K(A,A^*)$ vertically. For $e=0$ its rank is $64$ in all five rows.
For $e=1$ it has rank $63$ in all ten rows. These lower bounds are
again obtained modulo $65537$, this time separating the two real
equations before reduction. For the latter rows the kernel is
spanned by $S_-$ when $u=1$ and by $T'$ when $u=\cirdepth$.
Indeed $\Delta(R)S_-\Delta(R)^{\mathsf T}=S_-$, and in the other
five cases $T'$ is real. Each generator squares to $-I_8$,
excluding a real involution. For $e=2$, all changes are of the form
$\Delta(R)$, so $S_+$ itself gives a real parity, and $\PTO$ is
excluded by the absence of $\US$. The arithmetic for these
$72$ positions is checked in \texttt{anc/\allowbreak eight\_u.py}.

\paragraph{The first skew transpose positions through spectral depth three.}
\label{sec:eight-v}
The transpose gap $\VT\setminus\VS$ opens at eight by
\cref{prop:diamond-V}. We realize all $84$ interior candidates
with $0\le s\le3$ and $v\in\{1,\cirdepth\}$, as well as the two new
positions outside $\CC$ at these depths. In each spectral row there
are six possibilities for $(j,u,v)$ at each of $e=0,1,2$, and
three at $e=3$. The construction first chooses a real matrix
admitting a skew transpose coefficient. A complex orthogonal
similarity removes $\UA$ when $j=0$. Unitary changes of basis
then select the desired real coefficients.

\emph{Spectral choices and real conjugation coefficients.}
Put $D=\diag(1,-1,1,-1)$, $\Omega=J_0\otimes I_4$ with
$J_0=\left(\begin{smallmatrix}0&1\\-1&0\end{smallmatrix}\right)$,
and $\mathcal C(L)=(I+L)(I-L)^{-1}$. Use the matrices
\[
 \begin{gathered}
 C_0=\begin{pmatrix}1&2\\-2&-1\end{pmatrix}\oplus\diag(2,3),
 \qquad
 C_2=\begin{pmatrix}1&1\\-1&-1\end{pmatrix}\oplus\diag(2,3),\\
 C_1=C_2+I_4,\qquad C_3=\diag(1,2,3,4),\\[2pt]
 M=\begin{pmatrix}
 0&1&3&0\\2&1&1&1\\1&0&1&2\\1&0&1&1
 \end{pmatrix},\qquad
 R_0=\begin{pmatrix}
 0&1&1+\mathrm i&1\\0&0&1&0\\0&0&0&\mathrm i\\0&0&0&0
 \end{pmatrix},\qquad V=\mathcal C\bigl((R_0-R_0^\dagger)D/4\bigr).
 \end{gathered}
\]
Take $\epsilon=-1$ for $e=0,1$ and $\epsilon=1$ for $e=2,3$.
For each $s$ define $C,X,Y$ by
\[
\begin{array}{c|ccc}
 \epsilon&C&X&Y\\ \hline
 -1&VC_sV^{-1}&\operatorname{Re}C&(\operatorname{Im}C)D\\
  1&MC_sM^{-1}&(C+DC^{\mathsf T}D)/2&(C-DC^{\mathsf T}D)D/2
\end{array}
\]
In the first row $C_sD=DC_s^{\mathsf T}$ and
$VDV^\dagger=D$, the latter by the Cayley formula. Hence
$CD=DC^\dagger$. Both rows give $XD=DX^{\mathsf T}$ and
$Y^{\mathsf T}=-Y$. Set
\[
 A_0=\begin{pmatrix}X&Y\\ \epsilon DYD&X^{\mathsf T}\end{pmatrix},
 \quad
 S_\epsilon=\begin{pmatrix}0&2D\\ \epsilon D/2&0\end{pmatrix},
 \quad
 B=H A_0 H^{-1},\quad H=\diag(2Q,Q).
\]
Here $A_0$ is a seed for the chosen $s$, and
\[
 Q=I_4\quad(j>0),\qquad
 Q=\mathcal C\left(\frac{\mathrm i}{8}
 \begin{pmatrix}
 0&1&0&1\\-1&0&1&0\\0&-1&0&1\\-1&0&-1&0
 \end{pmatrix}\right)\quad(j=0).
\]
In either case $QQ^{\mathsf T}=I_4$ and $QD=DQ^*$.
The skew off-diagonal blocks give
$A_0\Omega=\Omega A_0^{\mathsf T}$ and $H\Omega H^{\mathsf T}=2\Omega$.
Also $A_0$ commutes with $\left(\begin{smallmatrix}0&D\\
\epsilon D&0\end{smallmatrix}\right)$. Consequently
\[
 B\Omega=\Omega B^{\mathsf T},\qquad
 BS_\epsilon=S_\epsilon B^*,\qquad S_\epsilon^2=\epsilon I_8.
\]

Conjugation by $\diag(I_4,D)$ changes $A_0$ to
$\left(\begin{smallmatrix}X&YD\\\epsilon YD&X\end{smallmatrix}\right)$.
Diagonalizing the two-by-two scalar factor splits it into
$X\pm\sqrt\epsilon\,YD$. For $\epsilon=-1$ these are $C,C^*$,
and for $\epsilon=1$ they are $C,DC^{\mathsf T}D$. Thus the
Jordan data consist of two copies of those of $C_s$. The first
block of $C_0$ has eigenvalues $\pm\mathrm i\sqrt3$.
The unique defective eigenvalue of $C_1,C_2$ is respectively
$1,0$, with largest block two. The last choice has simple real
spectrum before doubling. We exclude a positive diagonal metric
for this last row after the final change of basis.

\emph{Selecting the frames.}
Put $z=(3+4\mathrm i)/5$,
$G=\tfrac15\left(\begin{smallmatrix}3&4\mathrm i\\4\mathrm i&3
\end{smallmatrix}\right)$ and
\[
 \begin{gathered}
 R=G\oplus\diag(z,z^*),\qquad R_1=G\oplus I_2,\qquad
 R_2=\diag(1,1,z,z),\\
 \mathcal D(W)=W\oplus DW^*D,\qquad
 \Phi=\mathrm i I_4\oplus I_4,\qquad \Psi=\mathrm i\oplus I_7 .
 \end{gathered}
\]
For each row use $A=UBU^\dagger$ with the indicated unitary $U$.
Rows with two possible $j$ use the corresponding $Q$ above.
\[
\begin{array}{ccc|cc}
 j&u&v&U\ (e=0)&U\ (e=1,2)\\ \hline
 0&0&\cirdepth&R\oplus R^*&\mathcal D(R_2)\\
 1&\sqdepth&\cirdepth&R\oplus R^*&\mathcal D(R_2)\\
 0&0&1&R\oplus R_1&\mathcal D(R)\\
 1&\sqdepth&1&R\oplus R_1&\mathcal D(R)\\
 2&\sqdepth&1&R\oplus R&\mathcal D(R_1)\\
 3&\sqdepth&1&\Phi(R\oplus R)&\Phi\mathcal D(R_1)
\end{array}
\qquad
\begin{array}{ccc|c}
 j&u&v&U\ (e=3)\\ \hline
 1&\bothdepth&1&\Psi\\
 2&\bothdepth&\cirdepth&I_8\\
 3&\bothdepth&\cirdepth&\Phi
\end{array}
\]
The three coefficient tests reduce to the following products,
once the rank checks below give scalar joint commutant and
exclude $\UA$ for $j=0$. Every unitary coefficient of a given
type is then unique up to phase.
\[
 \begin{array}{c|ccc}
  &\text{transpose}&\text{adjoint }(j>0)&
       \text{conjugation }(j>0)\\ \hline
  \text{coefficient}&U\Omega U^{\mathsf T}&
       U\Omega U^\dagger&UU^{\mathsf T}
 \end{array}
\]
Indeed $B$ is real for $j>0$, so $\Omega$ then implements the
adjoint as well. For $U=U_1\oplus U_2$ the upper right blocks
in the first two products are $U_1U_2^{\mathsf T}$ and
$U_1U_2^\dagger$. The lower left blocks are their negative
transpose and negative adjoint, respectively. The first product
is always skew. It is real up to phase exactly in the
$\cirdepth$ rows. For example $G^2$ has both nonzero real
diagonal and purely imaginary off-diagonal entries, and occurs
up to phase in the $v=1$ rows except for $\Psi$, where the first
pair alone has the factor $\mathrm i$. The second product is
real skew for $j=2$ and purely imaginary symmetric for $j=3$.
For $j=1$ its upper right block contains incompatible phases
from $G^2$, the entries $z,z^*$ or $z^2$, or the single factor
$\mathrm i$ in $\Psi$. Thus no phase makes it real.
The last product is symmetric and real up to phase exactly when
$e=3$. In that case it is itself a real orthogonal parity.
For $j=0$ the absence of $\UA$ also excludes $\mathcal J$
by \eqref{eq:UA-J-UET-intersection}.

For $e=1,2$, $\mathcal D(W)$ fixes $S_\epsilon$ by congruence,
and the extra factor $\Phi$ multiplies it by $\mathrm i$.
Thus $S_\epsilon$ itself still intertwines conjugation.
At $e=2$ it is a real involution, and the absence of $\UO$
rules out orthogonal parity. At $e=1$ it has negative scalar
square and spans the real space by the calculation below.
For $e=0$ this space vanishes.

\emph{Exact rank checks.}
Use the row-order matrices $C(B),U(B),E(A)$ of the proof following
\eqref{eq:gi-ev-eight}, denoted here by $\mathcal L_c,\mathcal L_u,
\mathcal L_e$ to distinguish them from the matrices above.
With $K(P,Q)=P\otimes I_8-I_8\otimes Q^{\mathsf T}$ these are
\[
 \mathcal L_c=\begin{pmatrix}K(B,B)\\K(B^\dagger,B^\dagger)\end{pmatrix},\quad
 \mathcal L_u=\begin{pmatrix}K(B,B^*)\\K(B^\dagger,B^{\mathsf T})\end{pmatrix},\quad
 \mathcal L_e=\begin{pmatrix}\operatorname{Re}K(A,A^*)\\\operatorname{Im}K(A,A^*)\end{pmatrix}.
\]
For each $s=0,2,3$ the ranks modulo $101$ are as follows.
Take all real and imaginary parts and conjugates before
substituting $\mathrm i\mapsto10$, and reduce rational entries
using inverses of their denominators.
\[
\begin{array}{c|c|c|c}
 \text{matrix}&\text{choices at fixed }s&
 \text{number of tests}&\text{rank}\\ \hline
 \mathcal L_c&\epsilon=\pm1,\ Q\text{ either choice}&4&63\\
 \mathcal L_u&\epsilon=\pm1,\ j=0&2&64\\
 \mathcal L_e&e=0,\ \text{six rows}&6&64\\
 \mathcal L_e&e=1,\ \text{six rows}&6&63
\end{array}
\]
Each rank is a lower bound in characteristic zero. The identity
in the first kernel and $S_{-1}$ in the last supply the matching
upper bounds. The $s=1$ matrices differ from the $s=2$ matrices
by $I_8$, leaving all three tests unchanged. In the $s=3$ row
direct substitution gives $A_{12}A_{21}\notin[0,\infty)$ in all
$21$ choices. A positive diagonal metric $\diag(d_1,\ldots,d_8)$ would give
$A_{12}A_{21}=(d_1/d_2)|A_{12}|^2$, completing the spectral test.

Finally, add $\mathrm i I_8$ to the representatives of
$\wcode{331B|1}$ and $\wcode{332B|O}$. Their traces become
nonreal, and every transpose equation is unchanged. This supplies
the two exterior positions. All matrices, ranks and coefficient
checks are reproduced in \texttt{anc/\allowbreak eight\_v.py}.

\paragraph{Thirty-two positive diagonal examples by projection.}
\label{sec:eight-qd-projection}
All $26$ remaining candidates at $s=4$, $e\ne1$ in the two gaps
$u\in\{1,\cirdepth\}$ or $v\in\{1,\cirdepth\}$ are realized by one
construction. We include six of the $e=1$ positions in the same
table. For $a,b,c\in\{0,1,2,3\}$ set
\[
 Q_{16a+4b+c}=T_a\otimes T_b\otimes T_c,\qquad
 (T_0,T_1,T_2,T_3)=
 \left(I_2,\begin{pmatrix}0&1\\1&0\end{pmatrix},
 \diag(1,-1),\begin{pmatrix}0&1\\-1&0\end{pmatrix}\right).
\]
Each $Q_k$ is a signed permutation matrix and any two commute or
anticommute. Define the real-linear projections
\[
 \Pi_k(H)=\tfrac12(H+Q_k H^* Q_k^{\mathsf T})\quad(0\leq k\leq63),
 \qquad \Pi_{-1}(H)=H .
\]
Indeed $Q_k^2=\pm I$, and the two signs in the successive
conjugations cancel. The projections commute, preserve Hermiticity
and impose $HQ_k=Q_kH^*$ for each selected $k$. Use one fixed
integer seed. For $0\le i,j<8$ let $[x]_7$ denote the remainder in
$\{0,\ldots,6\}$ and put
\[
 R_{i+1,j+1}=[3i^2+2ij+j+i]_7-3+
 \mathrm i\bigl([2j^3-ij+i+2]_7-3\bigr).
\]
For the row $(a,b,r,p)$ of \cref{tab:eight-qd-projection} define
\[
 H=\Pi_r\Pi_b\Pi_a(R+R^\dagger),\quad
 D=\diag(2^{d_1},\ldots,2^{d_8}),\qquad
 A=WD^{-1}HDW^\dagger .
\]
The real diagonal matrices $D$ and the diagonal phases $W$ commute,
so $D^2$ is a metric for $A$. The vector $d$ depends on $(a,b)$
as follows.
\[
\begin{array}{cc|rrrrrrrr}
 a&b&\multicolumn{8}{c}{d}\\ \hline
 3&-1&0&0&1&1&-1&-1&2&2\\
 3&4,5&2&2&-2&-2&-1&-1&1&1\\
 48&-1&0&1&1&2&0&-1&-1&-2\\
 48&0&1&1&0&-1&-1&-1&0&1\\
 48&1&2&2&-1&-1&-2&-2&1&1\\
 48&21&2&1&-1&-2&-2&-1&1&2
\end{array}
\]
Write $z=(3+4\mathrm i)/5$. In the phase column $p$ the characters
$\mathtt{0},\mathtt{1},\mathtt{z},\mathtt{c}$ specify the entries
$1,\mathrm i,z,z^*$ of $W$ in order. The sole entry $\mathtt{powers}$
specifies $W=\diag(1,z,\ldots,z^7)$.

\begin{table}[!htbp]\centering\small
\caption{Positive diagonal representatives at size eight in the
antiunitary gap (left) and transpose gap (right).
An index $-1$ omits that projection.}
\label{tab:eight-qd-projection}
\setlength{\tabcolsep}{4pt}\renewcommand{\arraystretch}{1.22}
\begin{tabular}{@{}crrrc@{\qquad}crrrc@{}}
\toprule
Position & $a$ & $b$ & $r$ & $p$ & Position & $a$ & $b$ & $r$ & $p$\\
\midrule
\wcode{4001|-} & 3 & -1 & -1 & $\mathtt{00000001}$ & \wcode{4000|1} & 48 & -1 & -1 & $\mathtt{00000001}$\\
\wcode{410O|-} & 3 & -1 & 3 & $\mathtt{00000000}$ & \wcode{432B|O} & 48 & -1 & 0 & $\mathtt{00000000}$\\
\wcode{422O|B} & 3 & -1 & 4 & $\mathtt{00000000}$ & \wcode{431B|1} & 48 & -1 & 0 & $\mathtt{00000001}$\\
\wcode{4211|B} & 3 & -1 & 4 & $\mathtt{00000101}$ & \wcode{433B|O} & 48 & -1 & 0 & $\mathtt{00001111}$\\
\wcode{423O|B} & 3 & -1 & 4 & $\mathtt{01010101}$ & \wcode{4200|O} & 48 & -1 & 1 & $\mathtt{00000000}$\\
\wcode{420O|-} & 3 & -1 & 16 & $\mathtt{00000000}$ & \wcode{4200|1} & 48 & -1 & 1 & $\mathtt{00000011}$\\
\wcode{4201|-} & 3 & -1 & 16 & $\mathtt{00010001}$ & \wcode{4100|1} & 48 & -1 & 3 & $\mathtt{000000zc}$\\
\wcode{4011|S} & 3 & 4 & -1 & $\mathtt{00000001}$ & \wcode{411S|1} & 48 & 0 & 3 & $\mathtt{00zczczc}$\\
\wcode{4021|S} & 3 & 4 & -1 & $\mathtt{00000110}$ & \wcode{4100|O} & 48 & -1 & 48 & $\mathtt{00000000}$\\
\wcode{4031|S} & 3 & 4 & -1 & $\mathtt{00110101}$ & \wcode{401S|1} & 48 & 0 & -1 & $\mathtt{powers}$\\
\wcode{411O|S} & 3 & 4 & 3 & $\mathtt{00000011}$ & \wcode{421S|1} & 48 & 0 & 1 & $\mathtt{000000zc}$\\
\wcode{4211|S} & 3 & 4 & 17 & $\mathtt{00010010}$ & \wcode{422S|1} & 48 & 0 & 1 & $\mathtt{00zc00zc}$\\
\wcode{4221|S} & 3 & 4 & 17 & $\mathtt{0zz0c00c}$ & \wcode{421S|O} & 48 & 0 & 17 & $\mathtt{00zz00cc}$\\
\wcode{421O|S} & 3 & 4 & 21 & $\mathtt{00zczc00}$ & \wcode{411S|O} & 48 & 0 & 48 & $\mathtt{00zz00cc}$\\
\wcode{4231|S} & 3 & 5 & 16 & $\mathtt{0z0z0c0c}$ & \wcode{402S|1} & 48 & 1 & -1 & $\mathtt{00010010}$\\
 & & & &  & \wcode{403S|1} & 48 & 1 & -1 & $\mathtt{00011101}$\\
 & & & &  & \wcode{423S|1} & 48 & 21 & 22 & $\mathtt{0zz0c00c}$\\
\bottomrule
\end{tabular}
\end{table}

\emph{Why the projections choose the required coefficients.}
For $B=D^{-1}HD$, if $Q$ is a selected coefficient then
\[
  [D,Q]=0\ \Longrightarrow\ BQ=QB^*,\qquad
  DQD=Q\ \Longrightarrow\ BQ=QB^{\mathsf T}.
\]
The second equation uses $H^*=H^{\mathsf T}$. For $a=3$ the first
test holds with $Q=Q_a$, whereas for $a=48$ the second holds.
Both choices of $Q_a$ are skew. For the other diamond take $Q_b$
if $b\geq0$. When $b=-1$ take $Q_r$ for $(a,r)=(3,4),(48,0)$
and leave the other coefficient absent in the remaining rows.
The corresponding second or first test follows directly from $d$.
The coefficients for $A$ are therefore $U=WQW^{\mathsf T}$ for
conjugation and $V=WQW^{\mathsf T}$ for transposition, with their
respective choices of $Q$. When both exist $UV^\dagger$ is an
adjoint coefficient.

For every row with $r\geq0$ there is also a real coefficient
\[
 S=WD^{-1}Q_rDW^{\mathsf T},\qquad AS=SA^* .
\]
Indeed the products of the two phases at every nonzero entry of
$Q_r$ are real. Hence $S^2=SS^*=Q_r^2$, equal to $-I$ for $e=1$
and $I$ for $e=2,3$. For $e=3$ the matrix $S$ is also orthogonal.

\paragraph{One further position by a polynomial in a unitary.}
For \wcode{4101|-} let
\[
 \begin{gathered}
 Y=E_{17}+E_{23}+E_{45}+E_{13},\quad X=Y-Y^{\mathsf T},
 \quad C=(I+X)(I-X)^{-1},\quad S_0=CQ_3C^{\mathsf T},\\
 U=\diag(1,-1,\mathrm i,z)\otimes T_3,\qquad L=US_0^{\mathsf T},\\
 H=L+L^\dagger+\mathrm i\bigl(L^2-(L^\dagger)^2\bigr),\qquad
 D=\diag(1,2,3,4)\otimes I_2,\quad A=D^{-1}HD .
 \end{gathered}
\]
The real matrix $C$ is orthogonal. Both $S_0K$ and $UK$ are
antiunitaries of square $-I$, and each conjugates $L$ to $L^\dagger$.
Indeed $L=(UK)(S_0K)^{-1}$, and conjugating this product by either
factor reverses it. Thus both commute with the Hermitian $H$.
Since $U$ commutes with $D$, it remains an antiunitary coefficient
for $A$, while $S=D^{-1}S_0D$ is real and has square $-I$.

\emph{Exact certificates for all $33$ positions.}
In every example $A\ne A^\dagger$ and $A\ne A^{\mathsf T}$ by
substitution. To verify the negative tests, use
\[
 K(A,B)=A\otimes I_8-I_8\otimes B^{\mathsf T},\qquad
 L(A,B)=\begin{pmatrix}K(A,B)\\K(A^\dagger,B^\dagger)\end{pmatrix}.
\]
For $B=A^*,A^{\mathsf T},A^\dagger$ the rank of $L(A,B)$ is $63$
when the corresponding coefficient $U,V,UV^\dagger$ is supplied
and $64$ when it is absent. Thus every indicated coefficient spans
its matched space. Symmetry follows by transposing the generator,
and reality up to a phase is checked by multiplying it by the
conjugate of any nonzero entry. In particular, no $e=2$ example
has an orthogonal parity. For $e=0,1$ the matrix stacking the real
and imaginary parts of $K(A,A^*)$ has rank $64-e$. Thus the real
space vanishes for $e=0$ and is exactly $\R S$ with $S^2=-I$
for $e=1$. All these lower bounds on rank are obtained modulo $101$,
using $\mathrm i\mapsto10$ in the complex systems after clearing
denominators prime to $101$. The exhibited coefficients give the
opposite bounds. The calculations are reproduced in
\texttt{anc/\allowbreak eight\_qd.py}.

\paragraph{Ten further diagonal cases and the Hermitian endpoint.}
For the first nine positions use $Q_r,\Pi_r,R,z$ from
\cref{tab:eight-qd-projection} and its construction. Apply the
listed projections in order to $R+R^\dagger$ to obtain $H$. The
index $-38$ means the linear average
$(H+Q_{38}HQ_{38}^{\mathsf T})/2$. Form
\[
 D=\diag(2^{d_1},\ldots,2^{d_8}),\quad
 A=WD^{-1}HDW^\dagger,\qquad S=WD^{-1}Q_rDW^{\mathsf T},
\]
where $r$ is the first index. For $W$, use the previous phase
alphabet with $\mathtt{m}$ denoting $-\mathrm i$.
\begin{center}\small
\begin{tabular}{@{}clcl@{}}
\toprule
Code & Indices & Phases & $d$\\\midrule
\wcode{4100|-}&$50$&\texttt{0c0z0z0c}&$(1,2,-1,-1,1,1,0,2)$\\
\wcode{4100|B}&$43,22$&\texttt{0000zczc}&$(1,-1,0,0,0,0,-1,1)$\\
\wcode{4100|S}&$46,21$&\texttt{11mm0c0z}&$(-1,2,2,2,-2,-2,-2,1)$\\
\wcode{410B|-}&$11$&\texttt{00zc001m}&$(-1,-1,0,0,0,0,0,0)$\\
\wcode{410S|-}&$63,38$&\texttt{1zczczcm}&$(-1,2,-1,2,-1,0,-1,0)$\\
\wcode{4110|-}&$27,-38$&\texttt{0c00z000}&$(0,1,0,-1,2,0,-2,0)$\\
\wcode{411B|S}&$57,9,63$&\texttt{0c00z000}&$(1,-1,1,-1,-1,1,-1,1)$\\
\wcode{411S|B}&$3,20,29$&\texttt{001mzc00}&$(0,0,2,-2,2,-2,0,0)$\\
\wcode{411S|S}&$46,55,26$&\texttt{z0c0z1cm}&$(1,2,-2,-1,-1,-2,2,1)$\\
\bottomrule
\end{tabular}
\end{center}
In particular $Q_r$ is skew, and the two phases on each of its
pairs have real product. Thus $S$ is real and $S^2=-I$.

For \wcode{4111|S} use the following matrices, with $E_{ij}$ now
the eight-dimensional matrix units.
\[
 \begin{gathered}
 M=\begin{pmatrix}0&z\\z^*&0\end{pmatrix}\otimes I_4,\quad
 X=\begin{pmatrix}1&1\\1&-1\\1&1\\-1&0\end{pmatrix},\qquad
 S_0=T_3\otimes\bigl(I_4-2X(X^{\mathsf T}X)^{-1}X^{\mathsf T}\bigr),\\
 U_0=\diag(1,-(z^*)^2)\otimes\diag(z,1)\otimes T_3,\quad
 D=\diag(2,2,1,1,1/2,1/2,1,1),\\
 C=\mathrm i(E_{47}-E_{74}),\qquad B=(C+MCM)/2,\qquad
 F=(I+\mathrm i B)(I-\mathrm i B)^{-1},\qquad U=FU_0F^{\mathsf T}.
 \end{gathered}
\]
Here $F$ is unitary and commutes with $D,M$. Both $U$ and $S_0$
are skew unitary and satisfy $MQ=-QM^*$ for $Q=U,S_0$.
Consequently $M$ commutes with $L=US_0^{\mathsf T}$. Again take
$H=L+L^\dagger+\mathrm i(L^2-(L^\dagger)^2)$ and $A=D^{-1}HD$.
Then $S=D^{-1}S_0D$ is a real coefficient of square $-I$.
Since $DMD=M$ and $DU=UD$, the adjoint and antiunitary
coefficients $M,U$ survive, and $MU$ is a symmetric transpose
coefficient.

\emph{Verification of the ten positions.}
Each $A$ is non-Hermitian with metric $D^2$ and is not symmetric.
The real system for $AS=SA^*$ has rank $63$ modulo $101$ in
every case. The displayed $S$ therefore spans its real kernel,
giving $e=1$. By \cref{lem:eight-jo}, $j\geq2$ is impossible.
For reproducibility, use the matched system $L(A,B)$ defined
above for each $B=A^\dagger,A^*,A^{\mathsf T}$. For the latter
two targets also test the symmetric and real restrictions separately.
For a symmetric unknown add the columns indexed by $(i,j)$ and
$(j,i)$ for $i<j$ and retain each diagonal column once.
For real unknowns stack real and imaginary parts. In every
negative test the restricted system has full column rank modulo
$101$. For a positive test, take an exact nullspace basis
$Z_1,\ldots,Z_m$ of the corresponding system, reshaped as matrices.
In the basis returned by the elimination in
\texttt{anc/\allowbreak eight\_extra.py}, at least one of
$\sum_{i=1}^m t^{i-1}Z_i$ for $t=1,\ldots,9$ has rank eight.
Its polar factor gives the required coefficient. The rank test
certifies an actual invertible combination in every positive case.
Finally \cref{ex:ER-H-eight} supplies \wcode{513B|B}. Here
$A=A^\dagger$ gives $j=3$ and both symmetric unitary tests,
while $I_4\otimes T_3$ supplies both real orthogonal tests.

\begin{proof}[Conclusion of the proof of \cref{thm:full-eight-453}]
The four groups give $72+86+33+11=202$ distinct positions
beyond the $251$ previously constructed. In the interior the
counts are $4\cdot92+71+3+1=443$. Together with the ten exterior
choices these exhaust all but \eqref{eq:eight-twelve} and
\wcode{4111|B}. The two lemmas exclude all thirteen at eight.
The candidate list is unchanged at nine, where the lemmas
allow and realize just one further code. Disjoint scalar
extension preserves the other $453$ by
\cref{sec:witness-extension-rule}. In particular $211$ positions
first occur at eight and one at nine.
\end{proof}

\paragraph{Lookup and verification.}
The file \texttt{anc/\allowbreak size\_eight\_catalogue.csv} lists all $466$ decisions in both sizes
and the real and imaginary entries of all $453$ size-eight
witnesses in row order. The script \texttt{anc/\allowbreak size\_eight\_catalogue.py}
compares \cref{tab:eight-full-codes} with the constructed codes,
checks the disjoint extensions and runs the four construction
checks. The module \texttt{anc/\allowbreak late\_diagonal.py} checks the
additional ranks and block identities in \cref{thm:late-thirteen}.
The next subsection establishes the remaining lower bounds.

\begingroup\small
\setlength{\tabcolsep}{2pt}
\renewcommand{\arraystretch}{1.06}
\begin{longtable}{@{\extracolsep{\fill}}cccccccccr@{}}
\caption{All $443$ interior codes at eight. Fix $(e,j,u)$ and read
the possible $s$ in the column for $v$. A dash means no choice.
At nine add $4$ to the cell $(1,3,\sqdepth;\sqdepth)$.}
\label{tab:eight-full-codes}\\
\toprule
$e$ & $j$ & $u$ & $\varnothing$ & $1$ & $\sqdepth$ & $\cirdepth$ & $\bothdepth$ & $3$ & Count\\\midrule\endfirsthead
\multicolumn{10}{l}{\small Size eight, continued. Cells list $s$ for each $v$.}\\
\toprule
$e$ & $j$ & $u$ & $\varnothing$ & $1$ & $\sqdepth$ & $\cirdepth$ & $\bothdepth$ & $3$ & Count\\\midrule\endhead
\bottomrule\endfoot
$0$ & $0$ & $0$ & $0,1,2,3,4$ & $0,1,2,3,4$ & $0,1,2,3,4$ & $0,1,2,3$ & $0,1,2,3$ & $0,1,2,3$ & 27\\
$0$ & $0$ & $1$ & $0,1,2,3,4$ & -- & -- & -- & -- & -- & 5\\
$0$ & $0$ & $\sqdepth$ & $0,1,2,3,4$ & -- & -- & -- & -- & -- & 5\\
$0$ & $1$ & $0$ & $0,1,2,3,4$ & -- & -- & -- & -- & -- & 5\\
$0$ & $1$ & $1$ & -- & -- & $0,1,2,3,4$ & -- & $0,1,2,3$ & -- & 9\\
$0$ & $1$ & $\sqdepth$ & -- & $0,1,2,3,4$ & $0,1,2,3,4$ & $0,1,2,3$ & $0,1,2,3$ & -- & 18\\
$0$ & $2$ & $0$ & $0,1,2,3,4$ & -- & -- & -- & -- & -- & 5\\
$0$ & $2$ & $1$ & -- & -- & $0,1,2,3,4$ & -- & -- & -- & 5\\
$0$ & $2$ & $\sqdepth$ & -- & $0,1,2,3,4$ & $0,1,2,3,4$ & -- & -- & -- & 10\\
$0$ & $3$ & $0$ & $0,1,2,3,4$ & -- & -- & -- & -- & -- & 5\\
$0$ & $3$ & $1$ & -- & -- & $0,1,2,3,4$ & -- & -- & -- & 5\\
$0$ & $3$ & $\sqdepth$ & -- & $0,1,2,3,4$ & $0,1,2,3,4,5$ & -- & -- & -- & 11\\
$1$ & $0$ & $0$ & $0,1,2,3,4$ & $0,1,2,3,4$ & $0,1,2,3,4$ & $0,1,2,3,4$ & $0,1,2,3,4$ & -- & 25\\
$1$ & $0$ & $1$ & $0,1,2,3,4$ & -- & -- & -- & -- & -- & 5\\
$1$ & $0$ & $\sqdepth$ & $0,1,2,3,4$ & -- & -- & -- & -- & -- & 5\\
$1$ & $0$ & $\cirdepth$ & $0,1,2,3,4$ & -- & -- & -- & -- & -- & 5\\
$1$ & $0$ & $\bothdepth$ & $0,1,2,3,4$ & -- & -- & -- & -- & -- & 5\\
$1$ & $1$ & $0$ & $0,1,2,3,4$ & -- & -- & -- & -- & -- & 5\\
$1$ & $1$ & $1$ & -- & -- & $0,1,2,3,4$ & -- & $0,1,2,3$ & -- & 9\\
$1$ & $1$ & $\sqdepth$ & -- & $0,1,2,3,4$ & $0,1,2,3,4$ & $0,1,2,3,4$ & $0,1,2,3,4$ & -- & 20\\
$1$ & $1$ & $\cirdepth$ & -- & -- & $0,1,2,3,4$ & -- & -- & -- & 5\\
$1$ & $1$ & $\bothdepth$ & -- & -- & $0,1,2,3,4$ & -- & -- & -- & 5\\
$1$ & $2$ & $0$ & $0,1,2,3$ & -- & -- & -- & -- & -- & 4\\
$1$ & $2$ & $1$ & -- & -- & $0,1,2,3$ & -- & -- & -- & 4\\
$1$ & $2$ & $\sqdepth$ & -- & $0,1,2,3$ & $0,1,2,3$ & -- & -- & -- & 8\\
$1$ & $2$ & $\cirdepth$ & -- & -- & -- & -- & $0,1,2,3$ & $0,1,2,3$ & 8\\
$1$ & $2$ & $\bothdepth$ & -- & -- & -- & -- & $0,1,2,3$ & -- & 4\\
$1$ & $3$ & $0$ & $0,1,2,3$ & -- & -- & -- & -- & -- & 4\\
$1$ & $3$ & $1$ & -- & -- & $0,1,2,3$ & -- & -- & -- & 4\\
$1$ & $3$ & $\sqdepth$ & -- & $0,1,2,3$ & $0,1,2,3$ & -- & -- & -- & 8\\
$1$ & $3$ & $\cirdepth$ & -- & -- & -- & -- & $0,1,2,3$ & -- & 4\\
$1$ & $3$ & $\bothdepth$ & -- & -- & -- & -- & $0,1,2,3,5$ & -- & 5\\
$2$ & $0$ & $0$ & $0,1,2,3,4$ & $0,1,2,3,4$ & $0,1,2,3,4$ & $0,1,2,3,4$ & $0,1,2,3,4$ & -- & 25\\
$2$ & $0$ & $1$ & $0,1,2,3,4$ & -- & -- & -- & -- & -- & 5\\
$2$ & $0$ & $\sqdepth$ & $0,1,2,3,4$ & -- & -- & -- & -- & -- & 5\\
$2$ & $0$ & $\cirdepth$ & $0,1,2,3,4$ & -- & -- & -- & -- & -- & 5\\
$2$ & $0$ & $\bothdepth$ & $0,1,2,3,4$ & -- & -- & -- & -- & -- & 5\\
$2$ & $1$ & $0$ & $0,1,2,3,4$ & -- & -- & -- & -- & -- & 5\\
$2$ & $1$ & $1$ & -- & -- & $0,1,2,3,4$ & -- & $0,1,2,3,4$ & -- & 10\\
$2$ & $1$ & $\sqdepth$ & -- & $0,1,2,3,4$ & $0,1,2,3,4$ & $0,1,2,3,4$ & $0,1,2,3,4$ & -- & 20\\
$2$ & $1$ & $\cirdepth$ & -- & -- & $0,1,2,3,4$ & -- & -- & -- & 5\\
$2$ & $1$ & $\bothdepth$ & -- & -- & $0,1,2,3,4$ & -- & -- & -- & 5\\
$2$ & $2$ & $0$ & $0,1,2,3,4$ & -- & -- & -- & -- & -- & 5\\
$2$ & $2$ & $1$ & -- & -- & $0,1,2,3,4$ & -- & -- & -- & 5\\
$2$ & $2$ & $\sqdepth$ & -- & $0,1,2,3,4$ & $0,1,2,3,4$ & -- & -- & -- & 10\\
$2$ & $2$ & $\cirdepth$ & -- & -- & -- & -- & $0,1,2,3,4$ & -- & 5\\
$2$ & $2$ & $\bothdepth$ & -- & -- & -- & -- & $0,1,2,3,4$ & -- & 5\\
$2$ & $3$ & $0$ & $0,1,2,3,4$ & -- & -- & -- & -- & -- & 5\\
$2$ & $3$ & $1$ & -- & -- & $0,1,2,3,4$ & -- & -- & -- & 5\\
$2$ & $3$ & $\sqdepth$ & -- & $0,1,2,3,4$ & $0,1,2,3,4$ & -- & -- & -- & 10\\
$2$ & $3$ & $\cirdepth$ & -- & -- & -- & -- & $0,1,2,3,4$ & -- & 5\\
$2$ & $3$ & $\bothdepth$ & -- & -- & -- & -- & $0,1,2,3,4$ & -- & 5\\
$3$ & $0$ & $\bothdepth$ & $0,1,2,3,4$ & -- & -- & -- & -- & -- & 5\\
$3$ & $1$ & $\bothdepth$ & -- & $0,1,2,3,4$ & $0,1,2,3,4$ & -- & -- & -- & 10\\
$3$ & $2$ & $\bothdepth$ & -- & -- & -- & $0,1,2,3,4$ & $0,1,2,3,4$ & -- & 10\\
$3$ & $3$ & $\bothdepth$ & -- & -- & -- & $0,1,2,3,4$ & $0,1,2,3,4,5$ & $0,1,2,3,6$ & 16\\
\end{longtable}
\endgroup
\FloatBarrier

\subsection{Sharp minimum sizes for the thirteen delayed codes}
\label{sec:delayed-thirteen}
The two restrictions at eight have different consequences in larger
dimensions. The skew-rank argument forces three codes to wait until
sixteen. For the others the decisive quantity is the number of
directions of each sign available to an adjoint coefficient.

\begin{theorem}[First occurrences in the size-eight list]
\label{thm:late-thirteen}
The thirteen positions absent at eight have the following minimum
sizes. Every one persists in all larger dimensions.
\[
\begin{array}{c|cccccc}
 (s,e,j)\backslash(u,v)&(0,\varnothing)&(1,\sqdepth)&(\cirdepth,\bothdepth)&
 (\sqdepth,1)&(\sqdepth,\sqdepth)&(\bothdepth,\bothdepth)\\\hline
 (4,1,2)&12&14&16&14&11&10\\
 (4,1,3)&10&12&16&12&9&10
\end{array}
\]
The remaining position \wcode{4111|B} has minimum $16$.
Thus all $466$ positions in the candidate list at eight and nine
now have exact minima.
\end{theorem}

\begin{proof}
\emph{The three skew-rank bounds.}
The lower bound in \cref{lem:eight-sixteen} used only
$s=4$, $e=1$, $A\in\UA\setminus\US$ and $A\in\VS\cap\VO$.
In particular it applies to both \wcode{412O|B} and \wcode{413O|B}.

\emph{The definite subspace forced by $e=1$.}
For the other columns let $n<16$, $H=DAD^{-1}$ and
$T=\operatorname{Re}H+\operatorname{Im}H$ as in
\cref{lem:eight-jo}. The skew transpose obstruction for $T$
in the proof of \cref{lem:eight-sixteen} forces an irreducible
reducing block of dimension $d\geq8$. It is unique and occurs
once since $n<16$. Reality of $T$ makes its space invariant
under conjugation. For any real orthogonal adjoint coefficient
$O$, the real matched commutant element $DOD$ acts there as
$aI_d$ with $a\in\R\setminus\{0\}$. Replacing $O$ by $-O$
if necessary, take $a>0$. Congruence and the skew part give
\begin{equation}
 i_+(L)\geq8,\qquad
 \rank(O-O^{\mathsf T})\leq n-8,\qquad
 L=\tfrac12(O+O^{\mathsf T}),
 \label{eq:delayed-inertia}
\end{equation}
where $i_+$ counts positive eigenvalues. If $j=2$, $L$ must
be singular. Otherwise its sign is a symmetric orthogonal
adjoint coefficient, since $AL=LA^\dagger$ and $L^2$ commutes
with $A$. Moreover $\ker L=\ker(O^2+I)$ is even-dimensional,
so $j=2$ costs at least two zero directions.

\emph{Opposite signs in the two single gaps.}
Consider $(u,v)=(1,\sqdepth)$ or $(\sqdepth,1)$. Decompose $A$
unitarily into irreducibles. In the first case a negative-square
antiunitary block is necessary, and in the second a skew transpose
block is necessary. Either has dimension $k\geq8$ by the two
arguments in \cref{lem:eight-sixteen}, using real spectrum in
the first case. Write $W$ for its reducing space. Every unitary
or antiunitary symmetry in question, including one exchanging
$A$ and $A^\dagger$, preserves $W$ because it is the unique
irreducible summand of this dimension. The commuting unitary
$O^2$ is scalar on $W$. If that scalar differed from $1$, then
$O-O^{-1}$ would have rank at least $k$, contrary to
\eqref{eq:delayed-inertia}. Thus $O|_W$ is a Hermitian involution.

Let $\Theta$ be a commuting antiunitary on $W$. In the first
case $\Theta^2=-I$ and $(O\Theta)^2=I$. In the second the signs
are reversed. Indeed $O\Theta$ exchanges $A$ and $A^\dagger$,
and its coefficient is a unitary transpose coefficient. The
two squares are fixed by uniqueness up to phase on the irreducible
block. In either case $\Theta O=-O\Theta$ on $W$. The two
eigenspaces of $O|_W$ therefore have equal dimensions. At least
four negative directions of $L$ are necessary. Together with
\eqref{eq:delayed-inertia} this gives
\[
 n\geq8+4=12\quad(j=3),\qquad n\geq8+4+2=14\quad(j=2).
\]

\emph{The two small $j=2$ exclusions.}
Suppose $j=2$ and $n\leq11$. Then $E=\ker L$ has dimension
two. Its real orthogonal splitting $E\oplus E^\perp$ reduces
$A$ because $O^2$ commutes with $A$. On $E$, $O$ is a real
skew orthogonal matrix. In a real orthonormal basis its equation
gives $A_E=aI_2+\mathrm iY$ with $a$ real and $Y$ real traceless.
To reverse $Y$ by a real reflection, choose an orthonormal basis
making the traceless symmetric part off-diagonal and reflect
one axis. This reverses the skew part as well. Thus $A_E$
has orthogonal parity.

The complementary block $A_F$ inherits a positive real metric
by compression of $D^2$. It also inherits an invertible real
conjugation coefficient. Indeed add a real multiple of the
parity on $E$, extended by zero, to an invertible real
coefficient of $A$. Outside a finite set the whole coefficient
and its leading block are invertible. The Schur complement is
then an invertible real coefficient on $F=E^\perp$, by the four
block intertwining equations. It cannot give $A_F$ a parity
since parities on both blocks would give one on $A$.

Diagonalize the compressed metric by a real orthogonal change
on $F$. The adjoint coefficient restricts to $F$, so by
\cref{lem:eight-jo} either $A_F$ is Hermitian or it has size
nine and code \wcode{413S|S}. In both cases $A_F\in\US$.
This excludes \wcode{4120|-} through eleven. Through ten
only the Hermitian alternative remains, with a real orthogonal
conjugation coefficient by polar decomposition. Thus $A\in\UO$,
excluding \wcode{412S|S} through ten. All other lower bounds
in the table now follow from \cref{thm:full-eight-453}.

\emph{Conventions for the constructions.}
We specify a Hermitian $H$ and a real positive definite $F$,
initially in a convenient real orthonormal frame. Form
$A=F^{-1}HF$, then diagonalize $F$ by a real orthogonal change
of basis. This final step supplies the diagonal metric.
The remaining tests are invariant under this change, and $e$
is invariant under the initial real similarity. In every
construction $F O F=O$ for a real symmetric involution $O$
commuting with $H$, so $AO=OA^\dagger$. Write
\[
 R(t)=\tfrac12\begin{pmatrix}t+t^{-1}&t-t^{-1}\\
                       t-t^{-1}&t+t^{-1}\end{pmatrix},\qquad t>0 .
\]
Its eigenvalues are $t,t^{-1}$, and it preserves $\diag(1,-1)$
by congruence. All unspecified directions of $F$ are fixed.

\emph{Size ten for \wcode{4130|-}.}
Take $H=H_8\oplus100\oplus101$ with $H_8$ as in
\cref{lem:eight-jo}, $O=I_8\oplus(-I_2)$, and $R(2)$ on each
of the ordered pairs $(1,9),(3,10)$. The spectra are disjoint
and $F^2$ mixes the scalar lines with the first block.
Hence $e=1$ and $A\ne A^\dagger$.

If an antiunitary commuted with $A$, it would preserve the
simple eigenlines spanned by $b=F^{-1}e_9$ for $A$ and
$c=Fe_{10}$ for $A^\dagger$. For $k=1,2$ choose real
polynomials $f_k$ equal to $t^k$ on the spectrum of $H_8$ and
zero at $100,101$. The same antiunitary commutes with $f_k(A)$.
If it sends $b,c$ to $\alpha b,\beta c$, respectively, then
the conjugate of each $b^\dagger f_k(A)c$ equals
$\alpha^*\beta$ times that number. Their ratio must be real.
But
\[
 b^\dagger f_k(A)c=-(15/8)^2(H_8^k)_{13},\qquad
 (H_8)_{13}=\mathrm i,\qquad (H_8^2)_{13}=2+3\mathrm i.
\]
The contradiction excludes $\UA$ and hence $\VT$ by the
adjoint product rule.

\emph{A common size-twelve construction for \wcode{4131|S}
and \wcode{413S|1}.}
Write $J_0=\left(\begin{smallmatrix}0&1\\-1&0\end{smallmatrix}\right)$,
$\Omega=I_4\otimes J_0$, and set
\[
 \begin{gathered}
 B=\begin{pmatrix}0&1&0&\mathrm i\\1&1&1&1\\
 0&1&0&-\mathrm i\\-\mathrm i&1&\mathrm i&0\end{pmatrix},
 \qquad
 P=\left[e_1,\ e_3,\ \tfrac{3e_5+4\mathrm i e_7}{5},\
                      \tfrac{4e_6+3\mathrm i e_8}{5}\right],
 \quad N=\Omega P^*,\\
 H_+=PBP^\dagger+NB^*N^\dagger,\qquad H=H_+\oplus B^*,
 \qquad O=I_8\oplus(-I_4).
 \end{gathered}
\]
The columns of $P,N$ form a unitary basis. Consequently
$H_+\Omega=\Omega H_+^*$. Exchanging axes $1,3$ gives a real
parity $R$ for $B^*$. For a Hermitian $L$ let
$T_L=\operatorname{Re}L+\operatorname{Im}L$. Define
\[
 \mathcal K(Z)=
 \begin{pmatrix}
 Z\otimes I-I\otimes Z^{\mathsf T}\\
 Z^\dagger\otimes I-I\otimes Z^*
 \end{pmatrix}.
\]
The matched commutant ranks modulo $101$ of
$\mathcal K(T_{H_+})$ and $\mathcal K(T_{B^*})$ are $63$ and
$15$. They are exact since each kernel contains the identity.
Thus the two real matrices are unitarily irreducible and
inequivalent. Every real conjugation coefficient of $H$ is
therefore $a\Omega\oplus bR$ with $a,b\in\R$, by matching
each matrix and its transpose. This proves $e=1$ even though
the Hermitian blocks have common eigenvalues.

In the ordered unitary frame $(P,I_4,N)$, with $I_4$ denoting
the last four axes, prescribe $F=F_Q\oplus I_4$, where
\[
 C=\diag(5/4,5/4,1,1),\quad L_Q=\tfrac34(Q\oplus0_2),\quad
 F_Q=\begin{pmatrix}C&L_Q\\L_Q^{\mathsf T}&C\end{pmatrix},
 \qquad Q=J_0\ \text{or}\ I_2 .
\]
Only the first two columns of $P$ are mixed, and both are real.
Thus $F$ is real in the original frame. The two active pairs
carry $R(2)$ or $R(1/2)$ up to permutation, proving positivity
and $FOF=O$. The matrix in the displayed frame becomes
$K_Q\oplus B^*$, where
\[
 K_Q=F_Q^{-1}(B\oplus B^*)F_Q,\qquad
 U_\delta=\begin{pmatrix}0&I_4\\\delta I_4&0\end{pmatrix},
 \qquad V_\delta=\diag(I_4,-I_4)U_\delta ,
\]
with $\delta=-1$ for $J_0$ and $+1$ for $I_2$.
Since $F_Q$ commutes with $U_\delta$, the latter implements
conjugation on $K_Q$, and $V_\delta$ implements transpose.
Their transpose signs are $\delta,-\delta$. In each case
$\rank\mathcal K(K_Q)=63$ modulo $101$, so $K_Q$ is unitarily
irreducible and non-Hermitian. Its size precludes mixing with
the other summand under either unitary test. On $B^*$ both
symmetric tests hold by Hermiticity. Thus exactly one symmetric
test fails on the sum.

It remains to exclude real orthogonal coefficients for both
diamonds. If $S$ were real orthogonal with $AS=SA^*$, then
$FSF^{-1}=a\Omega\oplus bR$. The eigenvalues give
$|a|=|b|=1$. As in \cref{lem:eight-jo}, $S$ must commute with
$F$. This is impossible since $F$ mixes the first and last
blocks, which are the two eigenspaces of $(a\Omega\oplus bR)^2$.
The real product rule with $O$ excludes $\VO$ as well.
These calculations give precisely the two stated codes.

\emph{The remaining rows by separated sums.}
For $j=2,3$ use the blocks $C_2=\wmat[2]{432B|B}=2\sigma_y+\mathrm i\sigma_x$
and $C_3=2\sigma_x+\mathrm i\sigma_y$ from \cref{tab:full-two-integers}.
Both square to $3I_2$. Let $D_j$ be the representative of
$\wcode{42jO|B}$ in \cref{tab:eight-qd-projection}. Take
$\epsilon=1$ in \cref{ex:ER-H-eight}. In each row below, shift
the second block by $10000I$ before forming the direct sum.
\[
\begin{array}{c|c|c}
 \text{Position}&\text{Blocks before the shift}&\text{Size}\\\hline
 \wcode{41jB|B}&\wmat{513B|B},\ C_j&8+2\\
 \wcode{412S|S}&\wmat{413S|S},\ C_2&9+2\\
 \wcode{4120|-}&\wmat{4130|-},\ C_2&10+2\\
 \wcode{4121|S}&\wmat{4131|S},\ C_2&12+2\\
 \wcode{412S|1}&\wmat{413S|1},\ C_2&12+2\\
 \wcode{41jO|B}&\wmat{513B|B},\ D_j&8+8
\end{array}
\]
Both blocks have positive diagonal metrics and at least one is
non-Hermitian. The first excludes parity. Disjoint real spectra
force all intertwining equations to split, so the smaller
adjoint depth survives and each diamond arm survives exactly
when both summands have it. Together with
\cref{lem:eight-jo,lem:eight-sixteen} this attains every bound.
\end{proof}

\subsection{The eventual twenty-one-class catalogue}
\label{sec:full-stable}
The list at eight and nine omits $121$ candidates first allowed
by the joint restrictions at ten. We now show that every one
is attainable. The construction gives a common upper limit on
their first sizes, without assuming that each construction is
minimal.

\begin{theorem}[Stabilization of the 587 exact patterns at size sixteen]
\label{thm:stable-587}
The full catalogue has $575$ interior and $12$ exterior positions
in every dimension $n\geq16$. Equivalently,
\[
 \boxed{N_{21}(n)=587\quad\Longleftrightarrow\quad n\geq16.}
\]
The joint necessary tests in \cref{cor:three-better-bounds} are
sufficient in this range.
\end{theorem}
\begin{proof}
\emph{Counting the additions.}
The bound is $587$ from ten onward. The two additional exterior
codes, in $\CC\setminus\GG$ with $v=1,\cirdepth$, occur at ten
by \cref{prop:gi-ambient}. For the $119$ additional interior
positions the following table lists the exact ranges. Here
$s=0,1,2,3,4$ in every row. A sum of two codes denotes the
construction from their witnesses, shifting only the second
matrix by a sufficiently large real scalar. Its spectral depth
is at least four, so the shift preserves that depth. In
particular no defective zero eigenvalue of the first matrix
is moved. Spectral separation makes each of the other memberships
the conjunction of its two block tests.
\[
\begin{array}{c|c|c|c|c}
\text{Target}&e&j&\text{Count}&\text{Ordinary construction}\\\hline
\wcode{sej1|1}&0,1,2&1,2,3&45&\wcode{sej1|S}\oplus\wcode{42jS|1}\\
\wcode{se11|O}&0,1,2&1&14&\wcode{se11|B}\oplus\wcode{421S|O}\\
\wcode{se1B|1}&1,2&1&10&\wcode{se1B|S}\oplus\wcode{431B|1}\\
\wcode{se1O|1}&1,2&1&10&\wcode{se1O|S}\oplus\wcode{431B|1}\\
\wcode{sejB|O}&1,2&2,3&20&\wcode{sejB|B}\oplus\wcode{43jB|O}\\
\wcode{sejO|O}&1,2&2,3&20&\wcode{sejO|B}\oplus\wcode{43jB|O}
\end{array}
\]
Indeed these are the new choices for $(u,v)$ at the indicated $e$ in
\cref{tab:gi-uv-full,prop:gi-uv-split}, with $e,j$ restricted by
the two product rules, nesting and the split overlap. The second
row omits \wcode{4011|O} by \eqref{eq:qd-vo-er}. The ranges give
$24$ positions at each $s=0,1,2,3$ and $23$ at $s=4$.

\emph{The substitutions at $(s,e)=(4,1)$.}
The ordinary construction uses witnesses in \cref{tab:eight-full-codes}
except for the following substitutions. In the second and fifth
rows take
\[
 \wcode{4111|O}:\quad\wmat{411S|O}\oplus\wmat{4211|B},
 \qquad
 \wcode{41jB|O}:\quad\wmat{513B|B}\oplus\wmat{43jB|O}.
\]
This settles $115$ of the $119$ additions with blocks of size
at most eight. The first and last rows still require
$\wcode{41j1|1}$ and $\wcode{41jO|O}$ for $j=2,3$.

\emph{A twelve-dimensional block for both gaps.}
Use $H_8$ from \cref{lem:eight-jo} and form
\[
 H=H_8\oplus100I_2\oplus101I_2,\qquad
 O=I_8\oplus(-I_4),\qquad U=I_6\otimes J_0 .
\]
In the conventions of \cref{thm:late-thirteen}, let $F$ act by
$R(2)$ on $(1,9),(2,10)$ and by $R(3)$ on $(5,11),(6,12)$.
The four pairs are disjoint. Then $FOF=O$, $FU=UF$ and
$HU=UH^*$. Hence $A=F^{-1}HF$ has adjoint coefficient $O$,
conjugation coefficient $U$ and transpose coefficient $OU$.
Both of the latter are real skew orthogonal. The matched
commutant matrix $\mathcal K(A)$ of \cref{thm:late-thirteen}
has rank $143$ modulo $101$. The identity gives the exact
one-dimensional kernel. Thus $A$ is unitarily irreducible,
and neither skew coefficient can be replaced by a symmetric
one. The disjoint Hermitian summands give $e=1$. As before
$F^2$ mixes different spectral subspaces, so $A$ is
non-Hermitian. Real orthogonal diagonalization of $F$ yields
\wcode{413O|O}. The rank calculation is reproduced in
\texttt{anc/\allowbreak late\_diagonal.py}.

Take a separated sum of this matrix with \wmat[2]{432B|B},
\wmat{423S|S} or \wmat{422S|S}, respectively of sizes $2,3,4$,
from \cref{tab:full-two-integers,tab:three-full-codes,tab:four-full-codes}.
This realizes \wcode{412O|O}, \wcode{4131|1} and \wcode{4121|1}
in sizes $14,15,16$, respectively. These initial constructions give upper bounds. The sharp sizes are proved in \cref{thm:final-minima}.
All positions thus occur by sixteen and persist. Conversely,
\wcode{4111|B} cannot occur earlier by \cref{lem:eight-sixteen},
and every earlier candidate list is contained in the final one.
\end{proof}

\subsection{First dimensions of the last 119 interior codes}
\label{sec:final-minima}
The six rows of \cref{thm:stable-587} separate into two problems.
In $30$ positions $u=\bothdepth$, so both $\US$ and $\UO$ hold.
In the other $89$ neither diamond has a symmetric coefficient.
The two cases give different dimension bounds.

\begin{theorem}[Minimum sizes in the last six families]
\label{thm:final-minima}
Let $m_{21}(w)$ denote the first possible size of a full code in
the six rows of \cref{thm:stable-587}. For $u=\bothdepth$ use
\begin{equation}
\begin{array}{c|ccccc}
 e\backslash s&0&1&2&3&4\\\hline
 1&10&14&14&14&16\\
 2&12&12&12&12&14
\end{array}
\qquad
 (j,v)\in\{(1,1),(2,\cirdepth),(3,\cirdepth)\}.
\label{eq:final-b}
\end{equation}
For $u,v\in\{1,\cirdepth\}$ use
\begin{equation}
 \boxed{m_{21}(w)=10+2\,\mathbf 1_{\{j=2\}}+
 2\,\mathbf 1_{\{s=4,\ e=1,\ j\geq2\}}.}
 \label{eq:final-two}
\end{equation}
The formula applies only to the admitted words. In particular
\wcode{4011|O} is excluded by \eqref{eq:qd-vo-er}.
The distribution of first occurrences is
\[
\begin{array}{c|rrrr|r}
 s\backslash m_{21}&10&12&14&16&\text{Total}\\\hline
 0&16&8&0&0&24\\
 1,2,3\ \text{(each)}&13&8&3&0&24\\
 4&10&5&5&3&23\\\hline
 \text{Total}&65&37&14&3&119 .
\end{array}
\]
\end{theorem}

\begin{lemma}[The extra dimension cost of two antiunitary coefficients]
\label{lem:final-b}
The minima in \eqref{eq:final-b} are sharp.
\end{lemma}
\begin{proof}
\emph{Two separate summands.}
Suppose $n<16$. Normalize a real orthogonal conjugation coefficient
as in \cref{prop:gi-rub}. In a real orthogonal reducing decomposition
write $A=A_-\oplus A_+$, with a real skew orthogonal coefficient
$J$ of square $-I$ on the first part and an orthogonal parity on
the second. The first part lacks orthogonal parity since $e<3$.
On the other hand, $\VT\setminus\VS$ requires a skew transpose
irreducible summand of size at least eight by the multiplicity
argument in \cref{lem:eight-sixteen}. It is unique in this range.
Both commuting antiunitaries preserve its space and have the
same square there, by uniqueness up to phase. One squares to
$I$, so this summand lies in $A_+$. Consequently $\dim A_+\geq8$
and $0<\dim A_-\leq7$ is even.

\emph{When $e=1$.}
The first part cannot have any real parity. Its size is at least
two, and at least six under real spectrum by
\cref{cor:ER-real-collapse}. For $s=4$ compress the diagonal metric
to this real reducing subspace. Its positive real square root
conjugates $A_-$ to a Hermitian matrix with the same real
conjugation and parity tests. By \cref{thm:ER-H-seven-collapse}
this requires at least eight dimensions. These are the first-row
lower bounds after adding eight.

\emph{When $e=2$.}
A parity on the whole space need not preserve the prescribed
orthogonal splitting. We show directly that $\dim A_-=2$ is
impossible. In a real orthonormal frame the block is
\[
 A_-=aI_2+bJ_0+\mathrm iY,\qquad
 J_0=\begin{pmatrix}0&1\\-1&0\end{pmatrix},\qquad
 Y=Y^{\mathsf T}\ \text{real traceless}.
\]
Here $b\ne0$ and $Y\ne0$, since otherwise a reflection reversing
$Y$ or the identity gives orthogonal parity. The real commutant
of $A_-$ is $\R I_2$. Indeed a real matrix commuting with $J_0$
is in $\R I_2+\R J_0$, and $J_0Y=-YJ_0$.

For $B=A$ or $A_+$ let $\mathcal H_B$ be the real vector space
of real $Z$ satisfying $BZ=ZA_-$. With any real parity $\mathcal P_B$
on $B$, the map $Z\mapsto \mathcal P_B ZJ_0$ preserves $\mathcal H_B$ and
squares to $-I$. Both spaces therefore have even real dimension.
But the direct sum gives
$\dim\mathcal H_A=1+\dim\mathcal H_{A_+}$, a contradiction.
Hence the first part has size at least four.
At $s=4$, diagonalize the compressed metric by a real orthogonal
change. The size-five collapse $\QD\cap\UO=\QD\cap\PTO$
of \cref{prop:gi-rub} requires size at least six.

\emph{Attainment.}
The columns give the target depth $s$ of the direct sum. Each entry
specifies the code of its left block.
\[
\begin{array}{c|ccccc}
 e\backslash s&0&1&2&3&4\\\hline
 1&\wcode{013B|B}&\wcode{113B|B}&\wcode{213B|B}&\wcode{313B|B}&\wcode{513B|B}\\
 2&\wcode{023B|B}&\wcode{123B|B}&\wcode{223B|B}&\wcode{323B|B}&\wcode{423B|B}
\end{array}
\]
For $\wcode{513B|B}$ take $\epsilon=1$ in \cref{ex:ER-H-eight}.
For each other code use the leading principal block of order
\texttt{minimum\_size} in its row of \texttt{anc/size\_six\_catalogue.csv}.
For $\wcode{013B|B}$ the block from \cref{tab:full-two-integers}
is a real orthogonal conjugate of the indexed witness. Indeed,
\[
 R\wmat{013B|B}R^{\mathsf T}=\mathrm i(\sigma_x+\sigma_y),\qquad
 R=\frac{1}{\sqrt2}\begin{pmatrix}1&-1\\1&1\end{pmatrix}.
\]
For the size-four and size-six constructions see
\cref{prop:gi-rub,thm:full-six-242}.
For the three $(j,v)$ choices in \eqref{eq:final-b}, respectively,
adjoin the representatives of $\wcode{431B|1}$, $\wcode{432B|O}$
and $\wcode{433B|O}$ from \cref{tab:eight-qd-projection}, each
shifted by $10000I_8$. The shift separates the spectra. This proves
all thirty assertions, including the case where the first block
is Hermitian and the second sets $s=4$.
\end{proof}

\begin{lemma}[Two skew coefficients and a real adjoint coefficient]
\label{lem:final-double}
Every position covered by \eqref{eq:final-two} has at least the
stated dimension.
\end{lemma}
\begin{proof}
By \eqref{eq:gi-double-skew} the size is at least ten. For
$n\leq11$ the skew transpose obstruction requires an irreducible
summand $W$ of dimension at least eight, unique by size.
The orthogonal complement has dimension at most three, where
$\UA=\US$ by \cref{prop:UA-position}. The antiunitary obstruction
must therefore lie on $W$ as well. Its dimension is even,
and \cref{lem:gi-uv-eight} excludes eight. Thus $\dim W=10$.

If $j=2$, a real orthogonal adjoint coefficient $O$ must have
$\ker(O^2+I)\ne0$ by the sign argument following
\eqref{eq:delayed-inertia}, which uses only the adjoint equation
for this assertion. This kernel has even dimension. The unitary
$O$ exchanges $A$ and $A^\dagger$ and preserves $W$. Its square
acts there as a scalar. As $\dim W^\perp\leq1$, the kernel
must equal $W$. In particular $W$ is real and $O|_W$ has
eigenvalues $\pm\mathrm i$, each five times.
Let $\Theta$ be a commuting antiunitary on $W$. Both $\Theta$
and $O\Theta$ square to $-I$ because the two irreducible
coefficients are skew. Since $O^2=-I$ there,
$\Theta O=-O\Theta$. By antilinearity $\Theta$ preserves
each of the two eigenspaces of $O$, impossible for a
negative-square antiunitary in odd dimension. Hence $j=2$
requires at least twelve.

\emph{The additional cost at $(s,e)=(4,1)$.}
Assume $j\geq2$ and $n<16$. Both skew obstructions now require
irreducible blocks of dimension at least eight, by real spectrum
and \cref{prop:real-spectrum-unitary-square-gap,prop:diamond-V}.
They must occur on the same unique summand $W$. By
\eqref{eq:delayed-inertia} the rank of $O-O^{-1}$ is less than
eight, so $O^2|_W=I$. The same square calculation now gives
$\Theta O=O\Theta$ there.

Each sign space of $O|_W$ is a sum of quaternionic pairs.
Both have dimension at least four. To see this, use the proof
of \cref{lem:gi-uv-eight}, diagonalizing the Hermitian part
of $A|_W$ within the two sign spaces in orthonormal pairs
$x,-\Theta x$. The skew-Hermitian part connects only opposite
signs by quaternion blocks. An absent sign makes the matrix
Hermitian. If one sign has only one pair, the graph is a forest.
Independent rotations by unit quaternions along its edges make
all blocks scalar multiples of $I_2$. The first coordinates
of the pairs then give a nontrivial reducing subspace.
Both alternatives contradict irreducibility.
Thus the symmetric part of $O$ has at least four negative
directions after the sign choice of \eqref{eq:delayed-inertia}.
Adding its eight positive directions gives twelve, and $j=2$
requires two more zero directions. This proves the bound.
\end{proof}

\paragraph{Both skew gaps for $s=0,1,2,3$ and $e=0,1$.}
\label{sec:final-skew}
For each $s$ the following eight codes have minimum ten.
The letters above the columns denote the constructions below.
\[
\begin{array}{ccccc|cc|c}
 \multicolumn{5}{c|}{\mathrm{I}}&\multicolumn{2}{c|}{\mathrm{II}}&\mathrm{III}\\
 \wcode{s13O|O}&\wcode{s031|1}&\wcode{s11O|1}&\wcode{s011|O}&\wcode{s011|1}&
 \wcode{s131|1}&\wcode{s111|1}&\wcode{s111|O}
\end{array}
\]
The three remaining codes
$\wcode{s12O|O},\wcode{s021|1},\wcode{s121|1}$ have minimum
twelve by \cref{lem:final-double} and the construction at the end.
This includes the four previously known positions in
\eqref{eq:gi-uv-four}. Throughout, construct $s=0,2,3$ first,
and add $I_{10}$ to each $s=2$ matrix for $s=1$.

We use $\Omega,M,R$ of \eqref{eq:gi-uv-ten}, and $L,D,\Phi$ from
\eqref{eq:gi-uv-four}. Write $\mathcal C(X)=(I+X)(I-X)^{-1}$,
$Z=\diag(1,-1)$ and $F=\left(\begin{smallmatrix}0&1\\1&0\end{smallmatrix}\right)$.
For every seed $A$, the matrices $U,G$ below satisfy
\[
 AU=UA^*,\qquad AG=GA^\dagger,\qquad G^2=I.
\]
Here $G$ denotes a Hermitian unitary, possibly complex. Both $U$
and the transpose coefficient $GU$ are skew unitary.
Under a unitary change $A\mapsto VAV^\dagger$ the coefficients
become $VUV^{\mathsf T}$, $VGV^\dagger$ and $VGUV^{\mathsf T}$.
An additional real conjugation coefficient $S$ of square $-I$,
when used, transforms to $VSV^{\mathsf T}$ and we check its
reality after the transformation.

\emph{I. An indefinite change of basis.}
Start with $Y_3=\diag(0,1,2,3,4)$. For $s=0,2$ replace the
principal submatrix on axes $1,3$ by
$\left(\begin{smallmatrix}s/2&-1\\1&-s/2\end{smallmatrix}\right)$
to get $Y_s$. Set
\[
 T=\mathcal C\left(\begin{pmatrix}0&R\\R^\dagger&0\end{pmatrix}\right),
 \qquad A=T(Y_s\otimes I_2)T^{-1},
 \qquad U=\Omega,\quad G=M .
\]
The Cayley argument anticommutes with $M$ and commutes with
$\Omega K$, so $T^\dagger MT=M$ and $T\Omega=\Omega T^*$.
This gives the asserted equations because they hold before
similarity. The replaced block has eigenvalues $\pm\mathrm i$
for $s=0$ and is nonzero square-zero for $s=2$.
Use $V=I,\Phi,L,LD,L\Phi$ in the order of the five columns
of group I. Where $e=1$, the transformed $U$ itself gives $S$.

\emph{II. A product of two conjugate-linear maps.}
Write $M=\diag(m_1,\ldots,m_5)\otimes I_2$. Define a real
matrix $X$ with zero diagonal blocks and, for $i<j$, put
\[
 X_{ij}=a_{ij}F+b_{ij}Z,\qquad X_{ji}=-m_im_jX_{ij}.
\]
In lexicographic order of pairs $i<j$ use the following rows,
where each entry is the pair $(a_{ij},b_{ij})$.
\[
\begin{array}{c|ccccc}
 s &12&13&14&15&23\\ \hline
 0,3&(-1,1)&(-1,0)&(-1,0)&(0,0)&(1,0)\\
 2&(-1,1)&(0,0)&(-1,0)&(0,0)&(-1,1)\\ \hline
 s &24&25&34&35&45\\ \hline
 0,3&(-1,-1)&(0,-1)&(0,0)&(1,-1)&(1,0)\\
 2&(-1,-1)&(0,-1)&(-1,0)&(0,0)&(1,0)
\end{array}
\]
Take $c=2$ for $s=0$ and $c=24$ otherwise.
Let $y=(0,1,2,3,4)$ except for $s=2$, where $y=(0,1,0,2,3)$.
Set
\[
 \begin{gathered}
 W=\mathcal C(X/c),\qquad
 P=\diag\left(\frac{1+\mathrm i y_k}{1-\mathrm i y_k}\right)_{k=1}^5
     \otimes I_2,\qquad
 S=W\Omega,\quad U=P^\dagger\Omega,\quad G=M,\\
 C=WP,\qquad A=-\mathrm i(C-I)(C+I)^{-1}.
 \end{gathered}
\]
Since $X\Omega=-\Omega X$ and $X^{\mathsf T}M=-MX$,
$S^2=-I$ and $C^\dagger MC=M$. In fact $C=(SK)(UK)^{-1}$.
Both conjugate-linear maps square to $-I$, so each conjugates
$C$ to $C^{-1}$ and commutes with $A$. The Cayley formula
gives $AM=MA^\dagger$. For the two columns take respectively
\[
 V=I,\qquad V=\mathcal C\bigl(\mathrm i(S^{\mathsf T}S-SS^{\mathsf T})\bigr).
\]
The symmetric real difference anticommutes with $S$, since
$S^2=-I$. Thus the second $V$ is unitary and $VSV^{\mathsf T}=S$.

\emph{III. A real skew transpose coefficient.}
Let $W=\bigoplus_{k=1}^5\diag(d_k,d_k^{-1})$.
For $s=0,3$ set $d=(1,-1,3,4,5)$ and
\[
 T=\mathcal C\left(\frac1c
   \begin{pmatrix}0&R\\-R^\dagger&0\end{pmatrix}\right),\qquad
 G=TMT^\dagger,\qquad c=1\ (s=0),\quad c=10\ (s=3).
\]
For $s=2$ put $d=(9/2,-18,27/4,-12,200)$ and take
\[
 \begin{gathered}
 p=(3,0,1,0,7,0,1,0,0,0)^{\mathsf T},\\
 q=\begin{pmatrix}
 27\\2+14\mathrm i\\-11+25\mathrm i\\14-2\mathrm i\\-11-2\mathrm i
 \end{pmatrix}\oplus
 \begin{pmatrix}
 -2-6\mathrm i\\7-11\mathrm i\\-6+2\mathrm i\\60+30\mathrm i\\60-30\mathrm i
 \end{pmatrix},
 \qquad H=[p,\Omega p,q,\Omega q^*],\\
 G=2H(H^\dagger H)^{-1}H^\dagger-I .
 \end{gathered}
\]
In both formulas $G$ is a Hermitian involution commuting with
$\Omega K$, since the range of $H$ in the second is invariant
under this antiunitary. Now use
\[
 S=W\Omega,\qquad U=G\Omega,\qquad
 C=WG,\qquad A=C+C^{-1}-\delta_{s2}\tfrac{82}{9}I .
\]
The identity $W\Omega W=\Omega$ again gives $S^2=-I$ and
$C=(SK)(UK)^{-1}$. Inversion preserves $C+C^{-1}$, so both
maps commute with $A$. Also $GC G=C^\dagger$ and $GU=\Omega$.
For $s=2$ the vectors $x=(1,0,2,0,3,0,4,0,0,0)^{\mathsf T}$
and $y=9W^{-1}x$ satisfy $p=x+y$, $x^{\mathsf T}y=0$ and
$\|x\|=\|y\|$. The projection in $G$ gives $Gx=y$ and hence
$Cx=9x$. This accounts for the shift $9+1/9$.

\emph{Exact checks for the eight columns.}
Here are details to reproduce the finite computations in
\texttt{anc/\allowbreak final\_skew.py}.
In groups II and III let $f$ be the monic square-free part of
$\chi_A$, with the factor $t$ removed for $s=2$. At $s=0,3$
one obtains $\chi_A=f^2$ with $\deg f=5$. At $s=2$ one obtains
$\chi_A=t^4 f^2$ with $\deg f=3$ and $f(0)\ne0$.
Form the Sturm list starting with $f,f'$ and successively
negating the remainder. The variations at $-\infty,+\infty$
for both groups, in order $s=0,2,3$, are
$(4,1),(3,0),(5,0)$. Thus $s=0$ has nonreal spectrum.
Direct substitution gives $f(A)=0$ for $s=3$ and
$A^2f(A)=0$, $\rank A=8$, $\rank A^2=6$ for $s=2$,
so the only defect is at zero with index two. To exclude a
positive diagonal metric at $s=3$, the product $A_{ij}A_{ji}$
for the final matrix lies outside $[0,\infty)$ on the pairs
\[
 (1,5),\ (1,5),\ (1,2),\ (1,3),\ (1,2),\
 (1,5),\ (1,2),\ (3,5)
\]
in the order of the eight columns.

For the final $A$ use $\mathcal K(A)$ of \cref{thm:late-thirteen}
and stack the real and imaginary parts of
$A\otimes I-I\otimes A^\dagger$ to obtain $E(A)$ for the
real equation $AS=SA^*$. Reduce modulo $65537$, using
$\mathrm i\mapsto256$ in the first matrix after taking all
adjoints. The first rank is $99$ throughout. The identity
supplies the complementary upper bound, proving uniqueness of
each unitary coefficient up to phase. For each coefficient $B$,
take its first nonzero entry $b$ in row order and test whether
$b^*B$ is real. Applied to the adjoint, conjugation and transpose
coefficients, the test holds precisely in columns
$\{1,2,6\},\{1,3\},\{1,8\}$, respectively. The adjoint
coefficient is $M$ in all three real cases.

The rank of $E(A)$ is $100$ when $e=0$ and $99$ when $e=1$
except in columns six and eight at $s=2$, where it is $95$.
For rank $99$ the displayed real $S$ spans the kernel, excluding
parity. In the exceptional cases the right and left nullspaces
of $A$ have real bases, as verified by stacking the real and
imaginary parts of $A$ and $A^{\mathsf T}$ separately, each
giving rank eight. Their four outer products solve the real
equation and, with $S$, span the five-dimensional kernel.
Since $\ker A\subseteq\operatorname{im}A$ by the two rank
values, every outer product vanishes on $\ker A$. The real
nullspace is invariant under $S$, so the square of any real
coefficient restricts there to $-a^2I$ for some real $a$.
This excludes a parity in these two cases as well. Shifting
by $I$ for $s=1$ preserves all these intertwining equations.

Finally append $100I_2+\wmat{432B|B}$, using
$\wmat{432B|B}=\mathrm i\left(\begin{smallmatrix}0&2\\-1&0\end{smallmatrix}\right)$,
to each of the three $j=3$ columns. The characteristic
polynomials of the two blocks are coprime. The second block
sets $j=2$ and preserves the other four coordinates, giving all
three claimed size-twelve attainments.

\paragraph{Both skew gaps with a real parity at $s=0,1,2,3$.}
\label{sec:final-e2}
For each of these four spectral depths, seven positions with
$e=2$ lie in both $\UA\setminus\US$ and $\VT\setminus\VS$.
Five have minimum size ten and two have minimum size twelve.
The lower bounds are those of \cref{lem:final-double}. We construct
the five smallest witnesses from one ten-dimensional family.

\emph{A real change of basis preserving the two skew forms.}
Let
\[
 \begin{gathered}
 M=\diag(1,1,-1,-1,-1),\qquad H=M\oplus M,\qquad
 U=\begin{pmatrix}0&I_5\\-I_5&0\end{pmatrix},\qquad
 \mathcal P_0=\begin{pmatrix}0&I_5\\I_5&0\end{pmatrix}.
 \end{gathered}
\]
For $a<b$ and $|z|=1$ take $G_{ab}(z)$ to be the identity except
on axes $(a,b)$, where it has the block
\[
 \begin{pmatrix}c&dz\\-\epsilon dz^*&c\end{pmatrix},\qquad
 \epsilon=M_{aa}M_{bb},\qquad
 (c,d)=
 \begin{cases}
 (3/5,4/5)&\epsilon=1,\\
 (5/4,3/4)&\epsilon=-1.
 \end{cases}
\]
Since $c^2+\epsilon d^2=1$, each factor satisfies
$G_{ab}(z)M G_{ab}(z)^\dagger=M$. Define real $X,Y$ and set
\[
 \begin{gathered}
 X+\mathrm iY=G_{13}(\mathrm i)G_{24}(\mathrm i),\qquad
 R_0=\begin{pmatrix}X&Y\\-Y&X\end{pmatrix},\\
 V=G_{34}(\mathrm i)G_{35}(1)G_{12}(\mathrm i)G_{23}(1)G_{15}(1).
 \end{gathered}
\]
In particular $R_0HR_0^{\mathsf T}=H$, $R_0U=UR_0$, and $VMV^\dagger=M$.
Let $L_3=\diag(0,1,3,4,5)$. For $L_0,L_2$ replace the principal
block on axes $(1,3)$ of $L_3$ by
$\left(\begin{smallmatrix}1&t\\-t&-1\end{smallmatrix}\right)$
with $t=2,1$, respectively, and take $L_1=L_2+I_5$.
All four matrices satisfy $L_sM=ML_s^{\mathsf T}$. Thus
\[
 W_s=VL_sV^{-1},\qquad \widetilde B_s=R_0(W_s\oplus W_s^*)R_0^{-1},\qquad
 \mathcal P=R_0\mathcal P_0R_0^{-1}
\]
give $W_sM=MW_s^\dagger$ and
\[
 \widetilde B_s H=H \widetilde B_s^\dagger,\qquad \widetilde B_s U=U \widetilde B_s^*,\qquad
 \widetilde B_s\mathcal P=\mathcal P \widetilde B_s^*,\qquad \mathcal P^2=I_{10}.
\]
The last coefficient is real. Both $U$ and the transpose
coefficient $HU$ are skew orthogonal. The Jordan data consist
of two copies of those of $L_s$. The replaced block has square
$(1-t^2)I_2$, giving a nonreal pair for $s=0$ and a single
defective zero block in $L_2$. Shifting moves this defect to one
for $s=1$. For $s=3$ the diagonal metric test is given below.

\emph{Selecting the two orthogonal tests.}
Write $D_{ab}=E_{ab}+E_{ba}$ in size ten and use
\[
 \begin{aligned}
 R&=D_{13}-D_{68},\qquad S=D_{18}-D_{36},\\
 T&=D_{17}-D_{26}+D_{39}-D_{48},\qquad
 C_Z=(3I+\mathrm iZ)(3I-\mathrm iZ)^{-1}.
 \end{aligned}
\]
The matrices $R,S,T$ are real symmetric and each anticommutes
with $\mathcal P$ by substitution. Consequently $C_Z$ is unitary
and $C_Z\mathcal P C_Z^{\mathsf T}=\mathcal P$ for all the
choices below. The witnesses are $A=C_Z\widetilde B_sC_Z^\dagger$.
\[
\begin{array}{c|ccccc}
 Z&0&R&S&T&R+S\\\hline
 \text{Code}&\wcode{s23O|O}&\wcode{s21O|1}&
 \wcode{s211|O}&\wcode{s231|1}&\wcode{s211|1}
\end{array}
\]

\emph{Checking exactness.}
For $s=0,2,3$ the matched commutant matrix
$\mathcal K(\widetilde B_s)$ of \cref{thm:late-thirteen} has rank $99$
modulo $101$ with $\mathrm i\mapsto10$ after taking conjugates.
The identity certifies the opposite bound, and $\widetilde B_1=\widetilde B_2+I$
leaves the matrix unchanged. Each unitary witness is therefore
unique up to phase. The coefficients are
\[
 C_Z H C_Z^\dagger,\qquad C_Z U C_Z^{\mathsf T},\qquad
 C_Z H U C_Z^{\mathsf T}
\]
in the order $j,u,v$. Multiplying each by the conjugate of its
first nonzero entry and checking reality gives respectively
$Z\in\{0,T\}$, $Z\in\{0,R\}$ and $Z\in\{0,S\}$. In the first
test the real coefficient is $H$ itself. The last two coefficients
remain skew, so the symmetric tests fail and orthogonal parity
is impossible. The displayed real parity then gives $e=2$.
At $s=3$, substitution gives $A_{13}A_{31}\notin[0,\infty)$
for all five choices, excluding $\QD$.

Finally, take the two $j=3$ rows and append the disjoint summand
$100I_2+\mathrm i\left(\begin{smallmatrix}0&-1\\3&0\end{smallmatrix}\right)$
using $\wmat[2]{432B|B}$ from \cref{tab:full-two-integers}.
Its eigenvalues $100\pm\sqrt3$ are separated from the first block.
The sum sets $j=2$ and preserves all other digits, yielding
\wcode{s22O|O} and \wcode{s221|1} at size twelve.
The matrices, identities and ranks are reproduced in
\texttt{anc/\allowbreak final\_e2.py}.

\paragraph{Positive diagonal metric and the two simultaneous skew tests.}
\label{sec:final-qd}
Here are ten size-ten constructions, including all with $s=4$,
$e\in\{0,2\}$ and $j\ne2$ in the simultaneous gaps. They also
give three size-twelve constructions. The lower bounds for the
two sizes are in \cref{lem:final-double}.

Write $F_0=\left(\begin{smallmatrix}0&1\\1&0\end{smallmatrix}\right)$,
$Z_0=\diag(1,-1)$ and $J_0=Z_0F_0$. Define
\[
 \begin{gathered}
 M=(F_0\otimes I_4)\oplus I_2,\quad U=I_5\otimes J_0,\quad
 V=MU,\qquad \mathcal P=(I_2\otimes F_0\otimes Z_0)\oplus Z_0,\\
 D=\diag(2,3,1/2,1/3,1)\otimes I_2.
 \end{gathered}
\]
For $0\le i,j<10$, with $[a]_7$ the residue in $\{0,\ldots,6\}$,
use the ten-dimensional version of the earlier seed
\[
 R_{i+1,j+1}=[3i^2+2ij+j+i]_7-3+
    \mathrm i\bigl([2j^3-ij+i+2]_7-3\bigr).
\]
Starting at $H=R+R^\dagger$, perform the following replacements in order.
\[
 H\gets\tfrac12(H+UH^*U^{\mathsf T}),\qquad
 H\gets\tfrac12(H+MHM),\qquad
 H\gets\tfrac12(H+\mathcal P H^*\mathcal P)\quad\text{only if }e=2 .
\]
The projections commute, since $\mathcal P$ anticommutes with $U$ and
both commute with $M$. The result is Hermitian. For each row put
$W=\diag(\mathrm i^{b_1},\ldots,\mathrm i^{b_{10}})$ with bits
$b_1\cdots b_{10}$ as displayed. The representative is
\[
 G=WHW^\dagger,\qquad A=D^{-1}GD .
\]
\begin{center}\small
\begin{tabular}{@{}cl@{\qquad}cl@{\qquad}cl@{}}
\toprule
Position & Bits & Position & Bits & Position & Bits\\\midrule
\wcode{4011|1} & \texttt{0000000100} &
\wcode{4111|O} & \texttt{0001001000} &
\wcode{4211|O} & \texttt{0000111101}\\
\wcode{4031|1} & \texttt{0001000100} &
\wcode{4211|1} & \texttt{0000010100} &
\wcode{4231|1} & \texttt{0000000001}\\
\wcode{411O|1} & \texttt{0000001100} &
\wcode{421O|1} & \texttt{0000111100} &
\wcode{423O|O} & \texttt{0000000000}\\
\bottomrule
\end{tabular}
\end{center}
For the tenth position \wcode{4111|1} use the same formulas, now with
\[
 W=\diag(1,1,1,1,\mathrm i,-\mathrm i,\mathrm i,-\mathrm i,
               (3-4\mathrm i)/5,1).
\]
All have metric $D^2$. Because $DMD=M$ and $DU=UD$, the
adjoint, conjugation and transpose coefficients are respectively
$WMW^\dagger$, $WUW^{\mathsf T}$ and $WVW^{\mathsf T}$.
The last two are skew. For both choices of $H$ the matched
commutant matrix $\mathcal K(D^{-1}HD)$ of \cref{thm:late-thirteen}
has rank $99$ modulo $101$ after substituting $\mathrm i=10$.
The identity supplies the complementary upper bound. This proves
unitary irreducibility, in particular $A\ne A^\dagger$, and
uniqueness of the three unitary coefficients up to phase.
For each coefficient $Q$, take any nonzero entry $a$.
The test $a^*Q=aQ^*$ gives the indicated real orthogonal
memberships. Whenever the adjoint coefficient is real up to phase
it is already real symmetric. For $e=2$ the matrix
$W\mathcal P W^{\mathsf T}$ is a real involution intertwining $G,G^*$.
Real similarity gives the required parity for $A$, and no
orthogonal parity exists since $\US$ fails.

For $e\leq1$ test the real space $GT=TG^*$, whose dimension is
unchanged by the real similarity. Stack the real and imaginary
parts of $G\otimes I-I\otimes G^\dagger$. For \wcode{4011|1}
this has rank $100$ modulo $101$. For \wcode{4031|1} the rank
is $98$ and adjoining the rows $I_{10}\otimes e_9^{\mathsf T}$
still gives rank $98$ by rational elimination. Thus every real
solution kills $e_9$. In each $e=1$ case the rank modulo $101$
is $99$. Since $V=MU$ also intertwines $H,H^*$, we can use either
$U$ or $V$ or a linear combination. The real space is spanned by
$WQW^{\mathsf T}$ for the displayed choice of $Q$.
\[
 \begin{array}{c|ccc}
 \text{Position}&\wcode{411O|1}&\wcode{4111|O}&\wcode{4111|1}\\\hline
 Q&U&V&(3U+4\mathrm iV)/5
 \end{array}
\]
In the last case the combination is skew unitary because $U,V$
commute and $UV^\dagger=M=VU^\dagger$. Its congruence by $W$
is real by substitution. Each generator squares to $-I$,
excluding an involution.

Finally append $100I_2+\wmat{432B|B}$ to each $j=3$ example,
using $\wmat{432B|B}=\mathrm i
\left(\begin{smallmatrix}0&2\\-1&0\end{smallmatrix}\right)$.
The characteristic polynomials are coprime, and the new block
sets $j=2$ while preserving all the other tests. This gives
\wcode{4021|1}, \wcode{4221|1} and \wcode{422O|O} at twelve.
The ranks and coefficient checks are in
\texttt{anc/\allowbreak final\_qd.py}.

\paragraph{The last four diagonal positions.}
For \wcode{413O|O} the twelve-dimensional matrix in
\cref{thm:stable-587} already attains the lower bound.
We adapt its two paired scalings to obtain \wcode{4131|1}
without increasing the dimension.

Let $z=(3+4\mathrm i)/5$, $J_0=\left(\begin{smallmatrix}0&1\\-1&0\end{smallmatrix}\right)$
and $\Omega=I_4\otimes J_0$. For $0\leq i,j<8$ put
\[
\begin{gathered}
 P_{i+1,j+1}=[i+j^2+ij^2]_7-3,\qquad X=P-P^{\mathsf T},
 \qquad C=(I+X)(I-X)^{-1},\\
 W=C\Omega C^{\mathsf T},\quad
 U=\diag(z,\mathrm i,1,z^*)\otimes J_0,\quad L=UW^{\mathsf T},\\
 H_+=L+L^\dagger+\mathrm i\bigl(L^2-(L^\dagger)^2\bigr),\qquad
 H=H_+\oplus100I_2\oplus101I_2 .
\end{gathered}
\]
Here $[\,\cdot\,]_7$ denotes the residue in $\{0,\ldots,6\}$.
Both $UK$ and $WK$ have square $-I$ and conjugate their quotient
$L$ to its inverse. Thus both commute with $H_+$. For
$T=\operatorname{Re}H_++\operatorname{Im}H_+$ the rank of
$\mathcal K(T)$ is $63$ modulo $101$. Hence $T$ is unitarily
irreducible, and $W$ spans the real conjugation coefficients
of $H_+$ by the Hermitian bridge. As $W^2=-I$, no parity exists.
Since $\|H_+\|_2\leq4$, spectral separation gives $e=1$ for $H$.

Use exactly the same $F$ and $O$ as for \wcode{413O|O} in
\cref{thm:stable-587}. Then $FOF=O$ and $F$ commutes with
$U'=U\oplus zJ_0\oplus J_0$. For $A=F^{-1}HF$ the adjoint,
conjugation and transpose coefficients are $O,U',OU'$.
The last two are skew and neither is real up to a phase.
The rank of $\mathcal K(A)$ is $143$ modulo $101$, so these
coefficients are unique up to phase. This also rules out
Hermiticity. After the real orthogonal diagonalization of $F$
we have the required code. Explicitly, on each active pair use
$2^{-1/2}\left(\begin{smallmatrix}1&1\\1&-1\end{smallmatrix}\right)$.

Finally, append the separated block $10000I_2+\wmat[2]{432B|B}$
of \cref{tab:full-two-integers} to each of these two matrices.
It sets $j=2$ without changing the remaining memberships.
This gives \wcode{412O|O} and \wcode{4121|1} at fourteen.

\begin{proof}[Conclusion of the proof of \cref{thm:final-minima}]
\Cref{lem:final-b} covers $30$ positions. For the two skew
gaps the first four spectral depths give $44+28$ positions,
and the positive diagonal constructions give $13+4$ more.
These are disjoint by $(s,e,j,u\mid v)$ and attain
\cref{lem:final-double} in all $89$ cases.
In particular all $119$ new interior positions now have
matching lower bounds and explicit witnesses.
\end{proof}

\begin{corollary}[The full dimension sequence]
\label{cor:full-all-sizes}
Every exact code has a known minimum size. For $n\geq10$ the
counts are
\[
\begin{array}{c|rrrrrrr}
 n&10&11&12&13&14&15&\geq16\\\hline
 N_{21}(n)&524&525&565&565&581&581&587 .
\end{array}
\]
\end{corollary}
\begin{proof}
At nine there are $454$ positions. Of the thirteen delayed
positions in \cref{thm:late-thirteen}, one is already present.
The remaining twelve contribute $3,1,3,0,2,0,3$ first
occurrences at sizes ten through sixteen. The two exterior
positions appear at ten. Adding the last row of
\cref{thm:final-minima} gives increments $70,1,40,0,16,0,6$.
Persistence yields the displayed sequence.
\end{proof}

\Needspace{44\baselineskip}
\subsection{All positive intersections of the twenty-one classes}
\label{sec:positive-full}
A positive selection requires membership in each selected class,
leaving every other test unspecified. An exact code fixes every
test, including failures. The two counts stabilize at different
sizes.

\begin{theorem}[Distinct positive intersections in every size]
\label{thm:positive-586}
Among the $2^{21}-1$ nonempty selections of classes the numbers
of distinct matrix sets are
\[
\begin{array}{c|rrrrrr}
 n&1&2&3&4\text{--}5&6\text{--}7&\geq8\\\hline
 \text{Distinct positive intersections}&2&57&124&201&250&586 .
\end{array}
\]
All contain $\RSym$. Two selections give the same intersection
exactly when their closures below agree.
\end{theorem}
\Cref{fig:catalogue-growth} compares these numbers with the exact
pattern counts in \crefrange{sec:full-two-classification}{sec:full-eight-classification}
for $2\leq n\leq9$ and \cref{cor:full-all-sizes} for $n\geq10$.
At size two the $43$ exact codes of \cref{thm:full-two-43} give
$57$ distinct positive intersections. The latter count stabilizes at
size eight, although new exact codes still appear at sizes
$9,10,11,12,14$ and $16$. Why can a new pattern leave all positive
intersections unchanged?

% Series start at n=1. The plot and the aligned rows share the same data.
\begin{figure}[!htbp]
\centering
\begingroup
\definecolor{countExact}{HTML}{245884}
\definecolor{countPositive}{HTML}{995514}
\def\exactseries{2,43,110,182,187,242,242,453,454,524,525,565,565,581,581,587}
\def\positiveseries{2,57,124,201,201,250,250,586,586,586,586,586,586,586,586,586}
\begin{tikzpicture}[x=7.65mm,y=.100mm,inner sep=0pt,outer sep=0pt,
  guide/.style={draw=eulerH!30,line width=.4pt},
  exact/.style={draw=countExact,line width=1.15pt},
  positive/.style={draw=countPositive,dash pattern=on 3pt off 1.8pt,
                   line width=1pt},
  num/.style={font=\scriptsize\sffamily},
  callout/.style={font=\footnotesize,inner sep=1pt}]
\node[anchor=east,font=\footnotesize,text=eulerH] at (.60,671) {Count};
\foreach \h in {0,100,...,600}{
  \draw[guide] (.78,\h)--(16.33,\h);
  \node[anchor=east,num,text=eulerH] at (.58,\h) {\h};}
\foreach \x in {8,16}
  \draw[eulerH!60,densely dotted,line width=.6pt] (\x,0)--(\x,610);
\foreach \x in {1,...,16}
  \draw[eulerH] (\x,0)--(\x,-12);
% Straight segments join data at integer sizes only.
\foreach \v [count=\i,remember=\v as \prev (initially 2)] in \positiveseries{
  \ifnum\i>1 \draw[positive] (\i-1,\prev)--(\i,\v);\fi}
\foreach \v [count=\i,remember=\v as \prev (initially 2)] in \exactseries{
  \ifnum\i>1 \draw[exact] (\i-1,\prev)--(\i,\v);\fi}
% Open squares keep the positive series visible at near-coincidences.
\foreach \v [count=\i] in \positiveseries{
  \draw[countPositive,line width=.85pt,fill=white]
      ([shift={(-2.8pt,-2.8pt)}]\i,\v) rectangle
      ([shift={(2.8pt,2.8pt)}]\i,\v);}
\foreach \v [count=\i] in \exactseries
  \fill[countExact] (\i,\v) circle (1.65pt);
\draw[countPositive,line width=.55pt] (8,615)--(8,660)--(7.64,660);
\node[anchor=east,callout,text=countPositive] at (7.57,660)
  {$586$ from $n=8$};
\draw[countExact,line width=.55pt] (16,620)--(16,660)--(15.64,660);
\node[anchor=east,callout,text=countExact] at (15.57,660)
  {$587$ from $n=16$};
\draw[countExact,line width=.55pt] (8.12,441)--(8.55,360)--(8.86,360);
\node[anchor=west,callout,text=countExact] at (8.93,360)
  {$453$ at $n=8$};
\node[anchor=east,font=\footnotesize,text=eulerH] at (.56,-43) {Size $n$};
\foreach \i in {1,...,16}
  \node[num,text=eulerH] at (\i,-43) {\i};
\draw[guide] (-3.08,-75)--(16.48,-75);
\foreach \x in {8,16}
  \fill[softblue] (\x-.48,-76) rectangle (\x+.48,-198);
\draw[exact] (-3.04,-109)--(-2.27,-109);
\fill[countExact] (-2.655,-109) circle (1.65pt);
\draw[positive] (-3.04,-168)--(-2.27,-168);
\draw[countPositive,line width=.85pt,fill=white]
  ([shift={(-2.8pt,-2.8pt)}]-2.655,-168) rectangle
  ([shift={(2.8pt,2.8pt)}]-2.655,-168);
\node[anchor=west,num,text=countExact] at (-2.09,-109) {Exact patterns};
\node[anchor=west,num,text=countPositive] at (-2.09,-168) {Intersections};
\foreach \v [count=\i] in \exactseries
  \node[num,text=countExact] at (\i,-109) {\v};
\foreach \v [count=\i] in \positiveseries
  \node[num,text=countPositive] at (\i,-168) {\v};
\draw[guide] (-3.08,-199)--(16.48,-199);
\end{tikzpicture}
\endgroup
\caption[Exact patterns and positive intersections by size]{%
Exact membership patterns (filled circles) and distinct positive
intersections (open squares) for the twenty-one classes.
The segments connect integer sizes. At $n=8$ the number of
positive intersections reaches its final value of $586$, while
$134$ of the eventual $587$ exact patterns have yet to appear.
The last six patterns first occur at $n=16$.}
\label{fig:catalogue-growth}
\end{figure}

\begin{proof}
We use the usual closure operation from formal concept analysis
\cite{GanterRudolphStumme} on the finite table of realized patterns.
Let $\mathcal F_n$ consist of the subsets of the $21$ class names
specified by realized codes at size $n$. For a selection $S$ set
\[
 \operatorname{cl}_n(S)=\bigcap_{\substack{F\in\mathcal F_n\\S\subseteq F}}F.
\]
There is always a superset, since a real symmetric matrix belongs
to every class. The closure adds exactly the memberships forced
by $S$. Thus equal closures are necessary and sufficient for
equality of the resulting matrix sets.

The possible closures are all finite intersections of members
of $\mathcal F_n$. Indeed, any such intersection is fixed by
the closure operation, and every closure has this form. To
compute them start with the full set of names and, for each
realized membership set $F$, replace the current family
$\mathcal L$ by
\[
 \mathcal L\ \longleftarrow\
 \mathcal L\cup\{L\cap F:L\in\mathcal L\}.
\]
Induction on the number of processed codes proves this recursion.
Discard the empty set of names if it occurs, since it cannot
be the closure of a nonempty selection. For $n=1,2$ all matrices
belong to $\VS$, so the entire matrix space can itself be selected
by a positive condition. Starting at three an empty membership
pattern occurs outside $\CC$ with $v=\varnothing$.

\[
\begin{array}{c|rrrrrrrr}
 n&1&2&3&4&5&6&7&8\\\hline
 |\mathcal F_n|&2&43&110&182&187&242&242&453\\
 |\mathcal L|&2&57&125&202&202&251&251&587\\
 |\mathcal L\setminus\{\varnothing\}|&2&57&124&201&201&250&250&586
\end{array}
\]
The last column follows directly from the witnesses at eight.
As a second check, take the $21$ columns of the Boolean table
with one row per realized code and form the distinct conjunctions
of nonempty sets of columns. This gives the last row independently
of the closure recursion.

For the passage to all larger sizes, let $\mathcal F_\infty$
be the $587$ membership sets of \cref{thm:stable-587}.
Applying the recursion to this list gives exactly the same
$587$ sets, so the list is closed under intersection.
This is a finite Boolean check on words. It makes no spectral
separation assumption on arbitrary matrices. The recursion
on just the $453$ realized words at eight gives exactly this
same family, including the empty membership set.
Since $\mathcal F_8\subseteq\mathcal F_n$ for $n\geq8$ by
persistence, the closures at eight already exhaust all possible
closures thereafter. In particular, each later membership set
is already an intersection of membership sets realized at eight.
It preserves every implication among positive tests that held at
eight. At sixteen the only difference between the two totals is
the empty set of names. At smaller sizes there is no general rule
of subtracting one.

For example the positive requirements common to \wcode{513B|B}
and \wcode{4211|B} have the membership set encoded by
\wcode{4111|B}. At eight this is a closed selection. It
requires no failure of any additional test. A matrix with
exactly this code first occurs at sixteen.
\end{proof}

\paragraph{Reproducing the classification.}
The program \texttt{anc/\allowbreak full\_21\_closure.py} verifies both
series in \cref{fig:catalogue-growth} and checks the construction
rules against the candidate lists. The file \texttt{anc/\allowbreak full\_21\_catalogue.csv} lists all
$587$ words with their exact minimum sizes. To obtain the list
in dimension $n$, retain precisely the rows with minimum at most $n$.
The file \texttt{anc/\allowbreak final\_119\_witnesses.csv} gives every entry of
a minimum-size witness for each of the last $119$ interior codes,
including representatives of the seven codes already known to occur
at size ten. Its real and imaginary
columns use exact rational numbers and, where needed, $\sqrt2$.
The script \texttt{anc/\allowbreak final\_minima.py} reconstructs the matrices,
checks the ranks, identities and spectral data with the three
construction modules, and compares the result with the file.
\Cref{lem:final-b,lem:final-double} supply the lower bounds.
The file \texttt{anc/\allowbreak positive\_intersections.csv} lists each distinct
positive intersection by its closed selection in each dimension
range. To compare selections, intersect the membership lists
of all closed rows containing each selection and compare the
two results.
\FloatBarrier

\subsection{Reading arbitrary regions from the catalogue}
\begin{corollary}[Memberships and exclusions in all twenty-one classes]
\label{cor:catalogue-projection-rule}
Let $\mathcal W$ be the $587$ codes of \cref{thm:stable-587},
including the twelve exterior positions. Write $m_{21}(w)$ for
the first size of $w$. For a Boolean condition $F$ on the
twenty-one memberships put
\[
 d(F)=\min\{m_{21}(w):w\in\mathcal W,\ w\models F\},
 \qquad \min\varnothing=\infty .
\]
If $\mathcal V_n(F)$ denotes its region in $M_n(\C)$, then
\begin{align*}
 \mathcal V_n(F)\ne\varnothing
     &\iff d(F)\leq n,\\
 \mathcal V_n(F)\subseteq\mathcal V_n(G)
     &\iff d(F\land\neg G)>n,\\
 \mathcal V_n(F)\subsetneq\mathcal V_n(G)
     &\iff d(F\land\neg G)>n\ \text{and}\ d(G\land\neg F)\leq n.
\end{align*}
Equality holds precisely when both directional differences have
first dimension greater than $n$.
\end{corollary}
\begin{proof}
Every matrix has exactly one code, which fixes the truth value
of $F$. By \cref{cor:full-all-sizes} and the scalar extension rule
in \cref{sec:witness-extension-rule}, the codes present at size $n$
are precisely those with $m_{21}(w)\leq n$. This proves the first
equivalence, including the empty case. Applying it to the two
directional differences proves the remaining assertions.
\end{proof}

For example, $(\HH\cap\EE)\setminus\PP$ selects only
$\wcode{513B|B}$. Its minimum is eight by
\cref{thm:ER-H-seven-collapse,ex:ER-H-eight}. This recovers a
threshold used in constructing the catalogue.
For $w=\wcode{411B|1}$ each pair of coordinates is possible
at eight and $(s,e)=(4,1)$ requires eight. Yet the joint conditions
require sixteen by \cref{thm:final-minima}. Thus
\[
 m_{\mathrm{pair}}(w)=8,\qquad m_{21}(w)=16 .
\]
An Euler panel fixes its ambient set and the displayed tests.
For example, restricting the $43$ size-two codes and $110$
size-three codes of \cref{thm:full-two-43,thm:full-three-110}
to the positions in $\GG$ recovers the reductions in
\cref{tab:gi-low-dimensions}. To distinguish two intersections
one must exhibit a matrix in a directional difference, since
every positive intersection contains a real diagonal matrix.

\phantomsection\label{sec:minimum-witness-guide}
\paragraph{Finding a witness at its minimum size.}
In \texttt{anc/full\_21\_catalogue.csv} the field
\texttt{minimum\_size} gives $m_{21}(w)$. The program
\texttt{anc/lookup.py} filters the rows. See \texttt{anc/README.md}
for the commands. To find the first size of a region, keep the codes
satisfying its requirements and take the least recorded size.
For a representative at that size, use the construction for the
chosen code as follows.
\begin{itemize}
\item \emph{First size at most eight.} At size one take $[0]$ or
$[\mathrm i]$. For size two use \cref{tab:full-two-integers} and
the three exterior shifts in the proof of \cref{thm:full-two-43}.
At sizes three, four, six and eight the corresponding catalogue
files in \texttt{anc/} store the entries at the indicated size,
including extensions of smaller representatives.
For the five codes first occurring at five, use the constructions
in the proofs of \cref{thm:full-four-182,cor:full-five-187}.
No code first occurs at seven.
\item \emph{The thirteen delayed codes.} In \texttt{anc/size\_eight\_catalogue.csv},
the rows excluded at eight give their eventual minima. Use \cref{thm:late-thirteen} and the preceding
\cref{lem:eight-jo,lem:eight-sixteen} for the matrices at those
minima. In particular, $\wcode{4111|B}$ uses $\wmat{513B|B}$ at
$\epsilon=1$ and the representative of $\wcode{4211|B}$ in
\cref{tab:eight-qd-projection} shifted by $10000I_8$.
\item \emph{The remaining $121$ codes.} The two exterior cases
in $\CC\setminus\GG$ with $v=1,\cirdepth$ use the polynomial
construction in \cref{prop:gi-ambient} at size ten. The other
$119$ matrices are in \texttt{anc/final\_119\_witnesses.csv}
at the sizes proved in \cref{thm:final-minima}. For example,
$\wcode{411B|1}$ uses the same first block and shift as
$\wcode{4111|B}$, with the representative of $\wcode{431B|1}$ in
\cref{tab:eight-qd-projection} as the second block. It requires
both antiunitary arms and excludes both transpose arms. For
$\wcode{4111|B}$ the roles of the arms are reversed. Both minimum
sizes are sixteen.
\end{itemize}
Different witnesses for the
same code can have different spectra. For a larger size use the
disjoint scalar extension of \cref{sec:witness-extension-rule}.

\subsection{A catalogue application to five classes}
\label{sec:five-class-reductions}\label{sec:branch-intersections}
Consider all $2^5-1=31$ nonempty selections from
$\RR,\QQ,\PP,\mathcal J,\JO$. We ask how many distinct sets
their intersections define. The answer is $1$ at size one,
$9$ at size two and $17$ from size three onward.

To apply \cref{cor:catalogue-projection-rule}, record the five
memberships of each available code as a row of zeros and ones.
For a selection, multiply its columns entry by entry. Two
selections give the same set exactly when the resulting columns
agree. For instance, $\QQ\cap\JO$ and $\QQ\cap\JO\cap\PP$
coincide at size two by \eqref{eq:intersections-two-JO-in-P}.
At three the row of $\wmat{503S|S}$ separates them.
We give a direct proof using a short list of witnesses.

For each $\mathcal X\in\{\PP,\mathcal J,\JO\}$,
\begin{equation}
 \boxed{\mathcal X\cap\QQ
 =(\mathcal X\cap\RR)\cap
       \{A:A\text{ is diagonalizable}\}.}
 \label{eq:intersections-diagonalizable-layer}
\end{equation}
Thus diagonalizability distinguishes the positive-metric part of
$\mathcal X\cap\RR$ from the defective part. For $n\geq2$ the
latter contains $\wmat{233B|B}$ or its disjoint scalar extension.
The inclusions
\begin{equation}
 \HH\subseteq\QQ\cap\JO\subseteq\QQ\cap\mathcal J,
 \qquad \RR\cap\JO\subseteq\RR\cap\mathcal J
 \label{eq:intersections-common-chain}
\end{equation}
hold in every dimension. The intersection of all five classes
contains $\RSym$. From size two it also contains non-Hermitian
matrices, for instance $\wmat{433B|B}$ and its disjoint scalar
extensions. From size three the Hermitian triangle in
\cref{ex:hermitian-triangle} lies outside $\PP$.

All three classes $\PP,\mathcal J,\JO$ imply reality of the
characteristic coefficients. For each class, impose its own
witness condition and the Hermite--Sylvester test
$\MM(A)\succeq0$ for $\RR$. To impose $\QQ$, add a
diagonalizability test from \cref{sec:diagonalizability}.
The eight pair intersections and four additional triple
intersections are organized in \cref{sec:intersection-shared-regions}.

\subsubsection{Two-dimensional synthesis}
Restricting the size-two tests of \cref{sec:full-two-classification}
to these five classes gives the strict chains
\begin{align}
 \HH&\subsetneq\QQ\cap\JO\subsetneq
 \QQ=\QQ\cap\mathcal J=\QQ\cap\PP,\\
 \RR\cap\JO&\subsetneq\RR\cap\PP\subsetneq
 \RR\cap\mathcal J=\RR.
 \label{eq:intersections-two-chains}
\end{align}
Also $\QQ\cap\JO\subsetneq\RR\cap\JO$, witnessed by $\wmat{233B|B}$.
The coordinate proofs remain in \cref{sec:two-parity-local,sec:two-adjoint-local}.

\subsubsection{The reduced two-dimensional dictionary}
Assume $\chi_A$ has real coefficients and put
$a=\tr(A)/2$. Use the Pauli test
\eqref{eq:intersections-two-JO-Pauli} for $\mathsf O$ and
\eqref{eq:eight-two-P-test} for $\mathsf P$. By
\eqref{eq:intersections-two-spectral-test} the spectral predicates are
\begin{equation}
 \delta=\tfrac12\tr\bigl((A-aI)^2\bigr),\qquad
 \mathsf L_2:\ \delta\geq0,\qquad
 \mathsf Q_2:\ \delta>0\ \text{or}\ A=aI.
\end{equation}
The eight intersections reduce as follows, in the coordinate
and depth order of the table in \cref{sec:intersection-shared-regions}.
\begin{center}\small
\begin{tabular}{@{}lll@{}}
\toprule Inclusive code & Two-dimensional set & Explicit test after coefficient reality\\\midrule
\multicolumn{3}{@{}l}{$(s,e)$}\\[2pt]
$\loc{1200|.}$ & $\PP\cap\RR$ & $\mathsf P\land \mathsf L_2$\\
$\loc{3200|.}$ & $\QQ$ & $\mathsf Q_2$\\
\addlinespace[3pt]
\multicolumn{3}{@{}l}{$(s,j)$}\\[2pt]
$\loc{1010|.}$ & $\RR$ & $\mathsf L_2$\\
$\loc{1020|.}$ & $\JO\cap\RR$ & $\mathsf O\land \mathsf L_2$\\
$\loc{3010|.}$ & $\QQ$ & $\mathsf Q_2$\\
$\loc{3020|.}$ & $\JO\cap\QQ$ & $\mathsf O\land \mathsf Q_2$\\
\addlinespace[3pt]
\multicolumn{3}{@{}l}{$(e,j)$}\\[2pt]
$\loc{0210|.}$ & $\PP$ & $\mathsf P$\\
$\loc{0220|.}$ & $\PP\cap\JO$ & $\mathsf P\land\mathsf O$\\
\bottomrule
\end{tabular}
\end{center}
Among these eight selectors, only $\cset{3200|.}=\cset{3010|.}$ coincide.
The resulting seven
sets are distinct, as witnessed by $\wmat{433B|B},\wmat{233B|B},\wmat{033B|B},\wmat{331B|S},\wmat{031B|S},\wmat{201S|B}$
and $\wmat{013B|B}=J_0+\mathrm{i}\diag(1,-1)$ from \eqref{eq:JO-included-nonreal}.
The extra containments specific to this dimension include
\begin{equation}
 \begin{gathered}
 \QQ\cap\JO\subsetneq\RR\cap\JO\subsetneq\RR\cap\PP
                                    \subsetneq\RR\cap\mathcal J,\\
 \QQ\cap\JO\subsetneq\QQ\cap\PP=\QQ\cap\mathcal J
                                    \subsetneq\RR\cap\PP,\\
 \RR\cap\JO\subsetneq\PP\cap\JO\subsetneq\PP\cap\mathcal J.
 \end{gathered}
 \label{eq:eight-two-containments}
\end{equation}
For example $\wmat{233B|B}$ separates $\RR\cap\JO$ from $\QQ\cap\JO$, $\wmat{331B|S}$ separates
$\RR\cap\PP$ from $\RR\cap\JO$, $\wmat{201S|B}$ separates $\RR\cap\mathcal J$ from $\RR\cap\PP$, and
$\wmat{033B|B}$ separates $\PP\cap\JO$ from $\RR\cap\JO$. These are overlapping sets;
the displayed inclusions do not partition the matrices into disjoint pieces.

\subsubsection{Three-dimensional synthesis}
The two real nilpotent shifts in \cref{sec:three-adjoint-local}
illustrate the importance of the adjoint test.
The Jordan block $J_3(0)$ belongs to $\JO$, whereas the weighted
shift $\wmat{130B|-}$ lies outside $\mathcal J$.
In dimension three,
\begin{align}
 \HH&\subsetneq\QQ\cap\JO\subsetneq\QQ\cap\mathcal J
                      \subsetneq\QQ,\\
 \RR\cap\JO&\subsetneq\RR\cap\mathcal J\subsetneq\RR.
 \label{eq:intersections-three-chains}
\end{align}
The first line is separated by $\wmat{433B|B}\oplus[7]$, $\wmat{331B|S}\oplus[7]$,
and $\wmat{330B|-}$; the last two also separate the second line.
The sets $\QQ\cap\PP$ and $\QQ\cap\JO$ are incomparable,
using $\wmat{330B|-}$ and $\wmat{503S|S}$. The same witnesses work after
replacing $\JO$ by $\mathcal J$ or $\QQ$ by $\RR$.
The local repeated-root criterion is
\eqref{eq:intersections-three-Q-boundary}; the four PT-filtered
triple intersections and their intersection table are established in
\cref{sec:intersection-shared-regions}.

\subsubsection{Exactly which equalities depend on dimension}
After the two universal containment reductions, a nonempty selection
of the five classes can contain at most one spectral factor from
$\{\QQ,\RR\}$, at most one metric factor from
$\{\JO,\mathcal J\}$, and optionally $\PP$. This gives
$3\cdot3\cdot2-1=17$ reduced intersections comprising five original
classes, eight pairs and four triples. These sets overlap.

In dimension one all five classes are real scalars, so all seventeen
sets coincide. In dimension two the equalities above reduce them
to exactly nine distinct sets:
\begin{equation}
 \begin{gathered}
 \RR,\ \QQ,\ \PP,\ \mathcal J,\ \JO,
 \\
 \PP\cap\JO,\ \PP\cap\RR,\ \JO\cap\QQ,\ \JO\cap\RR.
 \end{gathered}
 \label{eq:eight-nine-two-sets}
\end{equation}
The two-level witnesses listed above distinguish every two entries
of this list.

From dimension three onward all seventeen reduced intersection sets of this five-class subfamily are distinct.
For a finite witness proof in dimension three, take the membership
rows for $\wmat{433B|B}\oplus[7]$, $\wmat{233B|B}\oplus[7]$, $\wmat{503S|S}$,
$\wmat{330B|-}$, $\wmat{331B|S}\oplus[7]$, $\wmat{201S|B}\oplus[7]$, and the three nonreal
rows $\wmat{033B|B}\oplus[7]$, $\wmat{013B|B}\oplus[7]$, $\wmat{031B|S}\oplus[7]$ in
the local branch comparisons. Record each witness's five membership
bits. For each reduced intersection, take the entrywise product of
the required columns. The seventeen resulting binary
columns are pairwise different. Thus each possible identification
is disproved by one of these explicit witnesses. In particular all
eight pair intersections and all four triple intersections are distinct in dimension three.

For higher dimensions, append distinct real scalar blocks outside
the spectra of each witness. The disjoint spectra force parity and
adjoint intertwiners to be block diagonal, so none of the exclusions
can disappear; positive-metric and real-spectrum membership also
persist exactly. This proves the same distinctness for every $n\geq3$.
Distinctness and the reduction rules also decide every containment
among these seventeen sets. In fact, $U\subseteq V$ holds exactly
when reducing the defining factors of $U\cap V$ returns those of $U$.
In dimension two, first apply the additional equalities listed above.
The same calculation on all realized codes is the projection
test of \cref{cor:catalogue-projection-rule}. The short lists
suffice here because the reductions already give the upper
bounds and the witnesses distinguish every surviving set.

\FloatBarrier
\section{Witness matrices and their certificates}
\label{sec:witness-certificates}
Each matrix below carries its exact five-coordinate code. We give
the entries first, then identify the memberships that follow from
the spectral and intertwining equations. \Cref{sec:five-slot-verification}
completes the tests for the individual representatives. In
\cref{tab:general-signed-ledger} we also give sharp minimum sizes
for the selections in dimensions six and eight, using the bracket
notation of \cref{sec:five-code-selections}.

\Needspace{11\baselineskip}
\subsection*{Six additional witnesses for the intersections}
\phantomsection\label{sec:auxiliary-examples}
The sixteen matrices of \cref{tab:optimal-separators} suffice for
the inclusion order. To isolate smaller regions we also need the
following examples. We give the checks in the base size, since
the scalar extension in \cref{thm:hierarchy-complete} preserves
all five coordinates. In the size-two formulas write
\[
 F=\begin{pmatrix}0&1\\1&0\end{pmatrix},\qquad
 Z=\diag(1,-1),\qquad
 J_0=\begin{pmatrix}0&1\\-1&0\end{pmatrix}.
\]

\phantomsection\label{ex:aux-triangular}
\paragraph{A triangular matrix with real spectrum.}
The two distinct real eigenvalues of
$\wmat{333B|B}=\begin{psmallmatrix}1&1\\0&2\end{psmallmatrix}$
give $\QQ$, while the unpaired upper entry excludes $\QD$.
Reality gives parity $I$. The symmetric orthogonal matrix
$(F-Z)/\sqrt2$ intertwines this matrix with both its adjoint
and its transpose. The matrix itself is nonsymmetric.

\phantomsection\label{ex:aux-L2}
\paragraph{Orthogonal adjoint symmetry without a symmetric witness.}
For $L_2=\wmat{432B|B}=\mathrm i
\begin{psmallmatrix}0&2\\-1&0\end{psmallmatrix}$,
$D=\diag(1,2)$ gives a positive diagonal metric, and $Z$ gives
orthogonal parity. The matrix is non-Hermitian.
The witness $J_0$ gives $\JO$, whereas the unequal singular
values in the proof of \cref{prop:skew-union-thresholds}
exclude $\JS$. The exchange $F$ is a transpose witness.

\phantomsection\label{ex:aux-G6}
\paragraph{A conjugate pair with orthogonal parity.}
In the family of \eqref{eq:intersections-two-families}, take
\[
 G(6)=\wmat{031B|S}=
 \begin{pmatrix}6\mathrm i&3-4\mathrm i\\3+4\mathrm i&-6\mathrm i\end{pmatrix}.
\]
Its square is $-11I$ and $F$ gives orthogonal parity. For either
orthogonal adjoint or orthogonal transpose similarity, $O$ must
commute with $X=3F$. Its two eigenspaces are lines, so $O$ is
one of $\pm I,\pm F$. With $Y=6Z-4J_0$, neither $Y^{\mathsf T}$
nor $FY^{\mathsf T}F$ equals $Y$ or $-Y$. This excludes both
$\JO$ and $\VO$. The size-two equalities $\mathcal J=\GG$
and $\VS=M_2(\C)$ complete the code.

\phantomsection\label{ex:aux-oblique}
\paragraph{A triangular matrix with oblique parity.}
For $\wmat{3200|S}$ in \eqref{eq:UA-PT-separation-three},
the parity and symmetric unitary transpose witness are given in
\eqref{eq:UA-PT-certificate-three}. Its three distinct real
eigenvalues give $\QQ$ and the unpaired entries exclude $\QD$.
The trace $\tr(A^2A^\dagger)=48-\mathrm i$ for this matrix
excludes $\UA$, hence $\PTO$ and, in size three, $\mathcal J$.
The imaginary part $E_{13}$ forces any real orthogonal transpose
witness to send $e_3$ to $\pm e_1$, impossible since the real
diagonal entries at these indices differ.

\phantomsection\label{ex:aux-T}
\paragraph{A matrix with a positive diagonal metric and no branch symmetry.}
The triangle $T=\wmat{4000|-}$ of
\eqref{eq:hierarchy-diagonal-triangle} is non-Hermitian and has
metric $\diag(1,2,3)$. As shown there, its diagonal real part
and the three nonzero off-diagonal pairs in its imaginary part
exclude $\EE$. The traces $\tr(T^2T^\dagger)=99+2\mathrm i$
and $\tr([T,T^\dagger]^3)=396$ exclude $\mathcal J,\UA,\VT$
by the same two tests used for $B_{12}$ in
\cref{thm:hierarchy-complete}.

\phantomsection\label{ex:aux-adjoint}
\paragraph{Adjoint symmetry with no other branch symmetry.}
Take
\begin{equation}
 \wmat{0030|-}=\begin{pmatrix}
 1&0&2\mathrm i&2\mathrm i\\
 0&2&2\mathrm i&-2\\
 2\mathrm i&2\mathrm i&3&0\\
 2\mathrm i&2&0&4
 \end{pmatrix},\qquad M=\diag(1,1,-1,-1).
 \label{eq:junction-singleton-J}
\end{equation}
Write $A=\wmat{0030|-}$. We have $AM=MA^\dagger$, giving $\JS$,
and $\tr(A^2)=-2$ excludes $\RR$.
Its Hermitian part $H=\diag(1,2,3,4)$ is real with distinct entries,
so a unitary coefficient for $AU=UA^*$ must be diagonal, say
$U=\diag(z_1,z_2,z_3,z_4)$. Indeed the matched adjoint equation
implies $HU=UH^*$. For $G=(A-A^\dagger)/(2\mathrm i)$ the remaining
condition is $GU=-UG^*$. The entries
$G_{13}=G_{14}=G_{23}=2$ force $z_1=z_2=-z_3=-z_4$,
whereas $G_{24}=2\mathrm i$ requires $z_2=z_4$. This excludes
$\UA$. Since $A\in\mathcal J$, membership in $\VT$ would also
give $\UA$, since $A\sim_u A^{\mathsf T}$ and
$A^\dagger\sim_u A$ imply $A^*\sim_u A^{\mathsf T}\sim_u A$.

For $\EE$ use $X=\operatorname{Re}A$. It has singleton blocks
$1,3$ and the block $\left(\begin{smallmatrix}2&-2\\2&4\end{smallmatrix}\right)$
on coordinates $2,4$, with pairwise disjoint spectra. Consequently
$XS=SX$ forces
\[
 S=\begin{pmatrix}a&0&0&0\\0&p&0&q\\0&0&b&0\\0&r&0&s\end{pmatrix}.
\]
The $(1,2)$ entry of $SY+YS=0$, $Y=\operatorname{Im}A$, gives
$r=0$. Commutation on the $2,4$ block then gives $q=0$ and $p=s$.
The nonzero $13,14,23$ entries of $Y$ require
$a+b=a+p=b+p=0$, so $S=0$. Thus $A\notin\EE$, completing
the verification of $\wcode{0030|-}$.

\subsection{Pauli matrices and three-dimensional witnesses}
\label{sec:low-dimensional-signed-catalogue}
\label{sec:all-class-low-dimensional-witnesses}
The representatives below also enter the constructions in
\cref{sec:full-three-classification,sec:full-four-classification}.
We verify them directly from the entries. The row number $k$ in
$W_k$ is local to the indicated table.

\subsubsection{Two-dimensional witnesses and exact verification}
\label{sec:signed-two-certificates}
In each row take $A=(\bm h+\mathrm i\bm g)\cdot\bm\sigma$
with the standard Pauli matrices. Here $\bm h\cdot\bm g=0$.
The scalar part is zero. This choice places every defective
eigenvalue in the table at zero, where \cref{prop:Nzero-test}
allows a Jordan block of size two.
\begin{center}\small
\renewcommand{\arraystretch}{1.26}
\begin{tabular}{@{}ccc@{}}
\toprule Exact code & $\bm h$ & $\bm g$\\\midrule
\catcodeword{001S|S} & $(1, 1, 0)$ & $(1, -1, 1)$\\
\catcodeword{003S|S} & $(1, 0, 0)$ & $(0, 1, 1)$\\
\catcodeword{011S|B} & $(1, 1, 0)$ & $(2, -2, 0)$\\
\catcodeword{013B|B} & $(0, 0, 0)$ & $(1, 1, 0)$\\
\catcodeword{021S|S} & $(1, 1, 1)$ & $(2, -1, -1)$\\
\catcodeword{023S|S} & $(2, 0, 0)$ & $(0, 1, 2)$\\
\catcodeword{031B|S} & $(1, 1, 0)$ & $(0, 0, 2)$\\
\catcodeword{033B|B} & $(0, 0, 0)$ & $(0, 1, 0)$\\
\catcodeword{033B|3} & $(0, 0, 0)$ & $(1, 0, 0)$\\
\catcodeword{201S|B} & $(1, 1, 0)$ & $(1, -1, 0)$\\
\catcodeword{221S|S} & $(2, 2, 1)$ & $(2, -1, -2)$\\
\catcodeword{223S|S} & $(5, 0, 0)$ & $(0, 4, 3)$\\
\catcodeword{231B|S} & $(1, 4, 1)$ & $(3, 0, -3)$\\
\catcodeword{233B|B} & $(1, 0, 0)$ & $(0, 1, 0)$\\
\catcodeword{233B|3} & $(1, 0, 0)$ & $(0, 0, 1)$\\
\catcodeword{321S|S} & $(1, 1, 1)$ & $(1, -1, 0)$\\
\catcodeword{323S|S} & $(2, 0, 0)$ & $(0, 1, 1)$\\
\catcodeword{331B|S} & $(1, 1, 0)$ & $(0, 0, 1)$\\
\catcodeword{433B|B} & $(2, 0, 0)$ & $(0, 1, 0)$\\
\catcodeword{333B|3} & $(2, 0, 0)$ & $(0, 0, 1)$\\
\catcodeword{533B|B} & $(0, 1, 0)$ & $(0, 0, 0)$\\
\catcodeword{633B|3} & $(0, 0, 0)$ & $(0, 0, 0)$\\
\bottomrule
\end{tabular}
\end{center}
The Pauli identity gives $A^2=\delta I$ with
$\delta=\lVert\bm h\rVert^2-\lVert\bm g\rVert^2$.
For $\bm g=0$ the two rows have $s=5,6$ according to whether
$h_y\ne0$ or $h_y=0$. For $\bm g\ne0$, a negative $\delta$ gives
$s=0$. In the six nonzero rows with $\delta=0$ we have
$A^2=0$, so $s=2$. For $\bm g\ne0$ and $\delta>0$ the eigenvalues
are real and distinct. The diagonal metric test in
\cref{thm:QD-cycles} distinguishes $s=3$ from $s=4$.
Complex symmetry is equivalent to $h_y=g_y=0$.
The tests in
\cref{eq:PT-orthogonal-two-test,eq:eight-two-P-test,eq:intersections-two-JO-Pauli}
decide $\PTO,\PP,\JO$. Write $A=X_0+\mathrm i Y$ with real
$X_0,Y$. The real invertibility test becomes
\begin{equation}
 A\in\EE\iff X_0=0\quad\hbox{or}\quad Y=0\quad\hbox{or}\quad
 \kappa:=h_x^2+h_z^2-g_y^2\ne0.
 \label{eq:small-catalogue-ER-two}
\end{equation}
Indeed, when $X_0,Y\ne0$, every real conjugation intertwiner is
$bX_0$, and $(bX_0)^2=b^2\kappa I$; invertibility requires
$\kappa\ne0$, whereas real involutivity requires $\kappa>0$.
The zero-part cases already admit real involutions. These tests
give $e$ and decide whether $j\geq2$. The remaining distinctions,
including $j=2$ versus $j=3$, follow from
\cref{sec:five-slot-verification}. For a complete list allowing
arbitrary scalar parts, see
\cref{tab:full-two-integers}.

\subsubsection{Twenty-four three-dimensional witnesses}
\label{sec:signed-three-certificates}
Each of the twenty-four codes below first occurs at size three.
None occurs in \cref{tab:full-two-integers}, and the real scalar
position already occurs at size two. The characteristic polynomials
and the following linear tests verify the displayed examples.
For the full list at size three see \cref{tab:three-full-codes}.

\begingroup\scriptsize
\setlength{\tabcolsep}{2.8pt}
\renewcommand{\arraystretch}{1.35}
\begin{longtable}{@{}ccll@{}}
\caption{Three-dimensional integer witnesses and their characteristic polynomials.}
\label{tab:small-catalogue-three-witnesses}\\
\toprule $k$ & Exact code & $W_k$ & $\chi_{W_k}(t)$\\\midrule
\endfirsthead
\toprule $k$ & Exact code & $W_k$ & $\chi_{W_k}(t)$\\\midrule
\endhead
\bottomrule\endfoot
1 & \catcodeword{0000|-} & $\begin{pmatrix}- \mathrm{i} & 0 & 1 + \mathrm{i}\\1 & \mathrm{i} & \mathrm{i}\\0 & 0 & 3\end{pmatrix}$ & $\left(t - 3\right) \left(t^{2} + 1\right)$\\[5pt]
2 & \catcodeword{0000|3} & $\begin{pmatrix}0 & 1 - \mathrm{i} & 0\\1 - \mathrm{i} & 1 + 2 \mathrm{i} & 0\\0 & 0 & - 2 \mathrm{i}\end{pmatrix}$ & $\left(t - 1\right) \left(t^{2} + 4\right)$\\[5pt]
3 & \catcodeword{000S|-} & $\begin{pmatrix}- \mathrm{i} & 1 & 1 + \mathrm{i}\\0 & \mathrm{i} & - 2 \mathrm{i}\\0 & 0 & 3\end{pmatrix}$ & $\left(t - 3\right) \left(t^{2} + 1\right)$\\[5pt]
4 & \catcodeword{0100|-} & $\begin{pmatrix}3 & 0 & 0\\-1 & - \mathrm{i} & 1\\3 - \mathrm{i} & -1 & \mathrm{i}\end{pmatrix}$ & $\left(t - 3\right) \left(t^{2} + 2\right)$\\[5pt]
5 & \catcodeword{010S|-} & $\begin{pmatrix}\mathrm{i} & 1 & 0\\-1 & - \mathrm{i} & 0\\-2 + \mathrm{i} & 4 + \mathrm{i} & 3\end{pmatrix}$ & $\left(t - 3\right) \left(t^{2} + 2\right)$\\[5pt]
6 & \catcodeword{0200|-} & $\begin{pmatrix}- \mathrm{i} & 0 & -2\\- \mathrm{i} & \mathrm{i} & 0\\0 & 0 & 3\end{pmatrix}$ & $\left(t - 3\right) \left(t^{2} + 1\right)$\\[5pt]
7 & \catcodeword{020S|-} & $\begin{pmatrix}- \mathrm{i} & - \mathrm{i} & 1 + \mathrm{i}\\0 & \mathrm{i} & 2\\0 & 0 & 3\end{pmatrix}$ & $\left(t - 3\right) \left(t^{2} + 1\right)$\\[5pt]
8 & \catcodeword{030B|-} & $\begin{pmatrix}0 & 1 & 1\\-1 & 0 & 1\\0 & 0 & 3\end{pmatrix}$ & $\left(t - 3\right) \left(t^{2} + 1\right)$\\[5pt]
9 & \catcodeword{1000|-} & $\begin{pmatrix}0 & 1 & \mathrm{i}\\0 & 0 & 2\\0 & 0 & 0\end{pmatrix}$ & $t^{3}$\\[5pt]
10 & \catcodeword{2000|3} & $\begin{pmatrix}1 & 1 & \mathrm{i}\\1 & 1 - 2 \mathrm{i} & 2 + \mathrm{i}\\\mathrm{i} & 2 + \mathrm{i} & -1 + 2 \mathrm{i}\end{pmatrix}$ & $t^{2} \left(t - 1\right)$\\[5pt]
11 & \catcodeword{100S|-} & $\begin{pmatrix}0 & 1 & 0\\- 2 \mathrm{i} & 0 & 2\\0 & \mathrm{i} & 0\end{pmatrix}$ & $t^{3}$\\[5pt]
12 & \catcodeword{203S|S} & $\begin{pmatrix}3 & 1 & 2 + 2 \mathrm{i}\\1 & 1 & 1 + \mathrm{i}\\-2 + 2 \mathrm{i} & -1 + \mathrm{i} & -3\end{pmatrix}$ & $t^{2} \left(t - 1\right)$\\[5pt]
13 & \catcodeword{1200|-} & $\begin{pmatrix}0 & - \mathrm{i} & \mathrm{i}\\0 & 0 & 2 \mathrm{i}\\0 & 0 & 0\end{pmatrix}$ & $t^{3}$\\[5pt]
14 & \catcodeword{220S|-} & $\begin{pmatrix}0 & 0 & - \mathrm{i}\\0 & 1 & -1 + \mathrm{i}\\0 & 0 & 0\end{pmatrix}$ & $t^{2} \left(t - 1\right)$\\[5pt]
15 & \catcodeword{130B|-} & $\begin{pmatrix}0 & 1 & 0\\0 & 0 & 2\\0 & 0 & 0\end{pmatrix}$ & $t^{3}$\\[5pt]
16 & \catcodeword{3000|-} & $\begin{pmatrix}-1 & 1 + \mathrm{i} & -1\\0 & 0 & 1 + 2 \mathrm{i}\\0 & 0 & 2\end{pmatrix}$ & $t \left(t - 2\right) \left(t + 1\right)$\\[5pt]
17 & \catcodeword{3000|3} & $\begin{pmatrix}- 4 \mathrm{i} & 3 + \mathrm{i} & 3 - \mathrm{i}\\3 + \mathrm{i} & -1 + 2 \mathrm{i} & 2 \mathrm{i}\\3 - \mathrm{i} & 2 \mathrm{i} & 1 + 2 \mathrm{i}\end{pmatrix}$ & $t \left(t - 1\right) \left(t + 1\right)$\\[5pt]
18 & \catcodeword{300S|-} & $\begin{pmatrix}-1 - \mathrm{i} & 1 & 1 + \mathrm{i}\\1 - \mathrm{i} & \mathrm{i} & - \mathrm{i}\\0 & 0 & 2\end{pmatrix}$ & $t \left(t - 2\right) \left(t + 1\right)$\\[5pt]
19 & \catcodeword{301S|S} & $\begin{pmatrix}5 & - 5 \mathrm{i} & 3 - 4 \mathrm{i}\\0 & -5 & 0\\3 + 4 \mathrm{i} & -4 + 3 \mathrm{i} & 5\end{pmatrix}$ & $t \left(t - 10\right) \left(t + 5\right)$\\[5pt]
20 & \catcodeword{303S|S} & $\begin{pmatrix}4 & 4 \mathrm{i} & 1\\- 4 \mathrm{i} & 8 & -1\\-1 & 1 & 20\end{pmatrix}$ & $t^{3} - 32 t^{2} + 258 t - 332$\\[5pt]
21 & \catcodeword{3200|-} & $\begin{pmatrix}-1 & 1 + \mathrm{i} & 1 - 2 \mathrm{i}\\0 & 0 & 1\\0 & 0 & 2\end{pmatrix}$ & $t \left(t - 2\right) \left(t + 1\right)$\\[5pt]
22 & \catcodeword{320S|-} & $\begin{pmatrix}0 & 0 & - \mathrm{i}\\-1 + \mathrm{i} & -1 & 1 + \mathrm{i}\\0 & 0 & 2\end{pmatrix}$ & $t \left(t - 2\right) \left(t + 1\right)$\\[5pt]
23 & \catcodeword{330B|-} & $\begin{pmatrix}-1 & 1 & 1\\0 & 0 & 1\\0 & 0 & 2\end{pmatrix}$ & $t \left(t - 2\right) \left(t + 1\right)$\\[5pt]
24 & \catcodeword{503S|S} & $\begin{pmatrix}-2 & -1 & 3 + 4 \mathrm{i}\\-1 & -4 & 1 + 3 \mathrm{i}\\3 - 4 \mathrm{i} & 1 - 3 \mathrm{i} & 2\end{pmatrix}$ & $t^{3} + 4 t^{2} - 40 t - 104$\\[5pt]
\end{longtable}
\endgroup

\paragraph{A linear certificate for the compact conditions.}
For clarity, the structural checks in the next table can be reproduced
by row reduction, rather than by solving for eigenvectors. Set
\begin{align*}
\mathfrak Z&=\{Z:AZ=ZA,\ A^\dagger Z=ZA^\dagger\},\\
\mathfrak L_J&=\{Z:AZ=ZA^\dagger,\ A^\dagger Z=ZA\},\\
\mathfrak L_U&=\{Z:AZ=ZA^*,\ A^\dagger Z=ZA^{\mathsf T}\},
\end{align*}
and let $d,d_J,d_U$ be their complex dimensions. Then
\begin{equation}
 A\in\mathcal J\iff d_J=d,\qquad
 A\in\UA\iff d_U=d.
 \label{eq:small-catalogue-compact-ranks}
\end{equation}
To prove these equivalences, decompose the finite-dimensional
$*$-representations defined by $(A,A^\dagger)$ and by the target pair
into irreducibles, with multiplicities $m_\alpha,n_\alpha$ over the
union of their irreducible types. Orthogonal complements of invariant
subspaces remain invariant, so these decompositions are completely
reducible. The two endomorphism algebras have the same dimension:
the adjoint target has the same commutant, and the conjugate target
has its complex conjugate. Thus
\[
 d=\sum_\alpha m_\alpha^2=\sum_\alpha n_\alpha^2,
 \qquad d_\bullet=\sum_\alpha m_\alpha n_\alpha,
 \qquad 2(d-d_\bullet)=\sum_\alpha(m_\alpha-n_\alpha)^2.
\]
Equality is exactly equivalence of the two representations, which
can be implemented unitarily. Equivalently, the polar factor of an
invertible matched-pair intertwiner is unitary and still intertwines.
This proves \eqref{eq:small-catalogue-compact-ranks}.

For the real conditions, put $A=X+\mathrm{i}Y$ and define
\begin{align*}
\mathfrak E&=\{S\in M_3(\R):XS=SX,\ YS=-SY\},\\
\mathfrak E_s&=\{S\in\mathfrak E:S^{\mathsf T}=S\},\\
\mathfrak O&=\{S\in M_3(\R):XS=SX^{\mathsf T},\ YS=-SY^{\mathsf T},
\ X^{\mathsf T}S=SX,\ Y^{\mathsf T}S=-SY\}.
\end{align*}
Their real dimensions are denoted $d_E,d_{E_s},d_O$.
An invertible member of $\mathfrak E$ is precisely an $\EE$ witness.
An invertible member of $\mathfrak E_s$ gives a $\PTO$ witness
by replacing $S$ with $S(S^2)^{-1/2}$; the converse is immediate.
An invertible member of $\mathfrak O$ gives a $\JO$ witness by its
real orthogonal polar factor. In each case, existence of an invertible
member of a linear space with basis $S_1,\ldots,S_m$ is equivalent to
$\det(\sum z_iS_i)$ not being the zero polynomial. A nonzero real
polynomial cannot vanish at every real point.

\begin{center}\small
\begin{tabular}{@{}crrrrrrr@{}}
\toprule $k$ & $d$ & $d_E$ & $d_{E_s}$ & $d_J$ & $d_O$ & $d_U$ & $\rho$\\\midrule
1 & 1 & 0 & 0 & 0 & 0 & 0 & ---\\
2 & 2 & 0 & 0 & 0 & 0 & 0 & ---\\
3 & 1 & 0 & 0 & 0 & 0 & 1 & ---\\
4 & 1 & 2 & 0 & 0 & 0 & 0 & ---\\
5 & 1 & 2 & 0 & 0 & 0 & 1 & ---\\
6 & 1 & 1 & 0 & 0 & 0 & 0 & ---\\
7 & 1 & 1 & 0 & 0 & 0 & 1 & ---\\
8 & 1 & 3 & 1 & 0 & 0 & 1 & ---\\
9 & 1 & 2 & 0 & 0 & 0 & 0 & 2\\
10 & 1 & 0 & 0 & 0 & 0 & 0 & 1\\
11 & 1 & 0 & 0 & 0 & 0 & 1 & 2\\
12 & 1 & 0 & 0 & 1 & 1 & 1 & 1\\
13 & 1 & 3 & 0 & 0 & 0 & 0 & 2\\
14 & 1 & 2 & 0 & 0 & 0 & 1 & 1\\
15 & 1 & 3 & 1 & 0 & 0 & 1 & 2\\
16 & 1 & 0 & 0 & 0 & 0 & 0 & ---\\
17 & 1 & 0 & 0 & 0 & 0 & 0 & ---\\
18 & 1 & 0 & 0 & 0 & 0 & 1 & ---\\
19 & 2 & 0 & 0 & 2 & 0 & 2 & ---\\
20 & 1 & 0 & 0 & 1 & 1 & 1 & ---\\
21 & 1 & 1 & 0 & 0 & 0 & 0 & ---\\
22 & 1 & 1 & 0 & 0 & 0 & 1 & ---\\
23 & 1 & 3 & 1 & 0 & 0 & 1 & ---\\
24 & 3 & 0 & 0 & 3 & 1 & 3 & ---\\
\bottomrule
\end{tabular}
\end{center}
Rows 1--8 have nonreal roots, so $s=0$. In rows 9--15 all
roots are real. Here $\rho=\rank q(A)>0$ for
$q=\chi_A/\gcd(\chi_A,\chi_A')$, proving defectiveness.
Direct multiplication gives $Aq(A)=0$ in rows 10, 12 and 14,
so $s=2$ there. The other four rows have $Aq(A)\ne0$ and
$s=1$ by \cref{prop:Nzero-test}.
Rows 16--23 have distinct real roots. In particular, the
unfactored cubic in row 20 has discriminant $2313392>0$.
The diagonal metric test gives $s=3$ in these eight rows.
Row 24 is Hermitian and nonsymmetric, hence has $s=5$.
Transpose symmetry is checked directly in the three matrices whose
codes end in $v=3$. All other displayed matrices are nonsymmetric.

For $e=0$, the real intertwiner space is zero except in row 9.
In that row direct solution gives
\[
 \mathfrak E=\left\{\begin{pmatrix}0&a&b\\0&0&2a\\0&0&0\end{pmatrix}
 :a,b\in\R\right\},
\]
whose determinant vanishes identically. Thus every $e=0$ exclusion is
exact, including the exceptional nonzero singular intertwiner space.
Rows 8, 15, and 23 are real matrices and use parity $I$.
For the remaining $e=2$ rows, explicit real involutions are:
\begin{center}\small
\begin{tabular}{@{}clcl@{}}
\toprule $k$ & $\mathcal P$ & $k$ & $\mathcal P$\\\midrule
6 & $\begin{pmatrix}-1 & 2 & 0\\0 & 1 & 0\\0 & 0 & -1\end{pmatrix}$ & 7 & $\begin{pmatrix}-1 & 0 & 0\\2 & 1 & -2\\0 & 0 & -1\end{pmatrix}$\\[4pt]
13 & $\begin{pmatrix}1 & -1 & 0\\0 & -1 & 0\\0 & 0 & 1\end{pmatrix}$ & 14 & $\begin{pmatrix}1 & 0 & 0\\0 & 1 & -2\\0 & 0 & -1\end{pmatrix}$\\[4pt]
21 & $\begin{pmatrix}1 & -2 & 0\\0 & -1 & 0\\0 & 0 & -1\end{pmatrix}$ & 22 & $\begin{pmatrix}1 & 0 & 0\\-2 & -1 & 0\\0 & 0 & -1\end{pmatrix}$\\[4pt]
\bottomrule
\end{tabular}
\end{center}
Their symmetric real intertwiner spaces are zero by the certificate
table, so these rows are outside $\PTO$.

Rows 4 and 5 have $e=1$. They are real-similar to
\[
 B=\begin{pmatrix}\mathrm{i}&1&0\\-1&-\mathrm{i}&0\\0&0&3\end{pmatrix},
 \qquad \wmat[\mathrm c]{0100|-}=R_4BR_4^{-1},\quad
 \wmat[\mathrm c]{010S|-}=R_5BR_5^{-1},
\]
where
\[
 R_4=\begin{pmatrix}0&0&1\\0&1&0\\-1&0&1\end{pmatrix},\qquad
 R_5=\begin{pmatrix}1&0&0\\0&1&0\\1&-1&1\end{pmatrix}.
\]
Disjoint block spectra force every real conjugation intertwiner for
$B$ to be $\diag(bJ_0,t)$, with
$J_0=\left(\begin{smallmatrix}0&1\\-1&0\end{smallmatrix}\right)$.
It is invertible for $bt\ne0$, but its square is
$\diag(-b^2,-b^2,t^2)$ and can never be $I$ over $\R$.
Real similarity transfers both conclusions, proving $\EE\setminus\PP$.
The rank table then distinguishes their antiunitary memberships.

The adjoint membership of rows 12 and 20 is implemented by the real
orthogonal matrix $\diag(1,1,-1)$, and row 24 uses $I$.
These witnesses are symmetric, so all three rows have $j=3$.
Row 19 has $d_J=d$ but $\mathfrak O=0$, proving $j=1$.
The other twenty rows have $d_J=0$, hence $j=0$.
Finally $d_U=d$ or $d_U=0$ decides membership in $\UA$.
Since $\UA=\US$ at $n=3$, a positive test gives
$u\in\{\sqdepth,\bothdepth\}$. The real orthogonal and transpose
tests in \cref{sec:five-slot-verification} determine the frames.

\subsection{Four-dimensional witnesses}
\label{sec:four-dimensional-signed-catalogue}
The antiunitary square distinguishes two kinds of witnesses
in dimension four. We first give a short test for this distinction.

\subsubsection{Testing the antiunitary square in dimension four}
The structural restriction needed for counting has already been proved
in \cref{prop:quaternion-adjoint-through-five}. We now express the
size-four square gap in the matched-space notation used to verify the
catalogue entries.
\begin{corollary}[A dimension and trace criterion for the antiunitary square]
\label{cor:four-quaternion-compact-test}
Let $A\in M_4(\C)\cap\UA$, and use the spaces and dimensions in
\eqref{eq:small-catalogue-compact-ranks}. Then $A\notin\US$ exactly
when $d=1$ and $\tr(LL^*)<0$ for a nonzero
$L\in\mathfrak L_U$.
\end{corollary}
\begin{proof}
By \cref{prop:quaternion-adjoint-through-five}, every matrix in the
size-four square gap is unitarily irreducible, hence has $d=1$.
When $A\in\UA$ and $d=1$, a nonzero $L\in\mathfrak L_U$ has
$L^\dagger L=\alpha I$, $\alpha>0$, and its normalized antiunitary
has square $\varepsilon I$, $\varepsilon=\pm1$. The sign equals
that of $\tr(LL^*)$. A positive sign supplies $\US$; a negative
sign excludes it, since all matched intertwiners are scalar multiples
of $L$. Conversely, if $A\in\UA$ is reducible at size four, no
irreducible quaternionic obstruction can fill the whole space, so
$A\in\US$. This proves the stated test.
\end{proof}

\subsubsection{Two exterior witnesses with mismatched Jordan partitions}
\label{sec:signed-four-ambient-certificates}
The symmetric witness $A_{\mathrm{mis}}$ of
\eqref{eq:symmetric-Jordan-mismatch} and the nonsymmetric witness
\[
 \begin{pmatrix}\mathrm{i}&1\\0&\mathrm{i}\end{pmatrix}
 \oplus(-\mathrm{i}I_2)
\]
both have characteristic polynomial $(t^2+1)^2$. At $\mathrm{i}$
there is one size-two Jordan block, while at $-\mathrm{i}$ there
are two size-one blocks. Therefore they lie in $\CC\setminus\GG$,
with respective fifth coordinates $3$ and $\bothdepth$.
For the second, use the exchange matrix on the first block and
the identity on the second. All descendants of $\GG$ are absent.
Both positions first occur at size four since $\CC=\GG$
through size three. For the other exterior positions see
\cref{tab:gi-ambient}.

\subsubsection{Twenty-one interior witnesses}
\label{sec:signed-four-interior-certificates}
The next table gives the matrices used in the branch comparisons
and in \cref{sec:full-four-classification}. The row numbers refer to
the certificates immediately below.
\begingroup\footnotesize
\setlength{\tabcolsep}{4pt}\renewcommand{\arraystretch}{1.0}
\begin{longtable}{@{}ccl@{}}
\caption{Four-dimensional witnesses in $\GG$ with their exact codes.}
\label{tab:four-signed-witnesses}\\
\toprule $k$ & Exact code & $W_k$\\\midrule\endfirsthead
\toprule $k$ & Exact code & $W_k$\\\midrule\endhead
\bottomrule\endfoot
1 & \catcodeword{0010|-} & $\begin{pmatrix}- 3 \mathrm{i} & 1 & - \mathrm{i} & 3 \mathrm{i}\\7 & 3 \mathrm{i} & -3 & -5\\- 5 \mathrm{i} & 3 & 3 \mathrm{i} & - 5 \mathrm{i}\\3 \mathrm{i} & 1 & - 13 \mathrm{i} & - 3 \mathrm{i}\end{pmatrix}$\\[6pt]
2 & \catcodeword{0011|S} & $\begin{pmatrix}-1 - \mathrm{i} & -1 & 1 & -1\\-1 - 2 \mathrm{i} & 1 - \mathrm{i} & \mathrm{i} & \mathrm{i}\\-1 & \mathrm{i} & -1 + \mathrm{i} & 2 + \mathrm{i}\\1 & \mathrm{i} & - \mathrm{i} & 1 + \mathrm{i}\end{pmatrix}$\\[6pt]
3 & \catcodeword{0030|-} & $\begin{pmatrix}-3 & 0 & 3 \mathrm{i} & 3 \mathrm{i}\\0 & -1 & 3 \mathrm{i} & -3\\3 \mathrm{i} & 3 \mathrm{i} & 1 & 0\\3 \mathrm{i} & 3 & 0 & 3\end{pmatrix}$\\[6pt]
4 & \catcodeword{0031|S} & $\begin{pmatrix}-2 & 4 + 3 \mathrm{i} & 5 & 0\\-4 + 3 \mathrm{i} & -2 & 0 & - 5 \mathrm{i}\\-5 & 0 & 3 & 4 + 3 \mathrm{i}\\0 & - 5 \mathrm{i} & -4 + 3 \mathrm{i} & 3\end{pmatrix}$\\[6pt]
5 & \catcodeword{0110|-} & $\begin{pmatrix}2 + 2 \mathrm{i} & -2 - 2 \mathrm{i} & -1 + \mathrm{i} & 1 - \mathrm{i}\\1 + \mathrm{i} & - 2 \mathrm{i} & -1 & - \mathrm{i}\\- \mathrm{i} & 2 \mathrm{i} & 0 & 0\\\mathrm{i} & 0 & 0 & 0\end{pmatrix}$\\[6pt]
6 & \catcodeword{011O|S} & $\begin{pmatrix}0 & 0 & - \mathrm{i} & 0\\0 & 0 & 0 & \mathrm{i}\\-1 & 0 & -1 & 1\\0 & -1 & -1 & -1\end{pmatrix}$\\[6pt]
7 & \catcodeword{0130|-} & $\begin{pmatrix}3 & 3 & 0 & 3 \mathrm{i}\\-3 & -1 & 3 \mathrm{i} & 0\\0 & 3 \mathrm{i} & 1 & 3 + 3 \mathrm{i}\\3 \mathrm{i} & 0 & -3 + 3 \mathrm{i} & -3\end{pmatrix}$\\[6pt]
8 & \catcodeword{012O|B} & $\begin{pmatrix}0 & 1 & \mathrm{i} & -1\\-1 & 0 & 1 & - \mathrm{i}\\\mathrm{i} & -1 + \mathrm{i} & 0 & -1\\1 + \mathrm{i} & - \mathrm{i} & 1 & 0\end{pmatrix}$\\[6pt]
9 & \catcodeword{012O|3} & $\begin{pmatrix}0 & 0 & -1 - \mathrm{i} & 1\\0 & 0 & -1 & -1 + \mathrm{i}\\-1 - \mathrm{i} & -1 & 1 & \mathrm{i}\\1 & -1 + \mathrm{i} & \mathrm{i} & 1\end{pmatrix}$\\[6pt]
10 & \catcodeword{0210|-} & $\begin{pmatrix}-3 & 0 & - 2 \mathrm{i} & -5 - 4 \mathrm{i}\\12 + 12 \mathrm{i} & 3 & -8 + 4 \mathrm{i} & -6 - 8 \mathrm{i}\\16 + 4 \mathrm{i} & 20 + 24 \mathrm{i} & 3 & 12 + 12 \mathrm{i}\\12 - 24 \mathrm{i} & - 12 \mathrm{i} & 0 & -3\end{pmatrix}$\\[6pt]
11 & \catcodeword{021O|S} & $\begin{pmatrix}\mathrm{i} & -1 & - \mathrm{i} & \mathrm{i}\\1 & - \mathrm{i} & \mathrm{i} & \mathrm{i}\\- \mathrm{i} & 0 & 0 & -1 + \mathrm{i}\\0 & \mathrm{i} & 1 + \mathrm{i} & 0\end{pmatrix}$\\[6pt]
12 & \catcodeword{0220|-} & $\begin{pmatrix}-1 & 1 - \mathrm{i} & 1 - \mathrm{i} & -2 + \mathrm{i}\\-1 - \mathrm{i} & -1 - \mathrm{i} & 2 & 1 + \mathrm{i}\\-1 + \mathrm{i} & - 2 \mathrm{i} & 1 - \mathrm{i} & -1 + \mathrm{i}\\- \mathrm{i} & -1 - 3 \mathrm{i} & 1 - \mathrm{i} & 1 + 2 \mathrm{i}\end{pmatrix}$\\[6pt]
13 & \catcodeword{022O|B} & $\begin{pmatrix}- \mathrm{i} & 1 & - \mathrm{i} & \mathrm{i}\\-1 & \mathrm{i} & \mathrm{i} & \mathrm{i}\\-1 + \mathrm{i} & 1 - \mathrm{i} & 0 & -1 - \mathrm{i}\\-1 - \mathrm{i} & -1 - \mathrm{i} & 1 - \mathrm{i} & 0\end{pmatrix}$\\[6pt]
14 & \catcodeword{1010|-} & $\begin{pmatrix}0 & 1 & \mathrm{i} & -1\\-4 & 0 & -1 & \mathrm{i}\\2 \mathrm{i} & -2 & 0 & 1\\-4 & - 2 \mathrm{i} & -2 & 0\end{pmatrix}$\\[6pt]
15 & \catcodeword{1030|-} & $\begin{pmatrix}0 & 1 & \mathrm{i} & 1\\0 & 0 & 1 & - \mathrm{i}\\0 & 0 & 0 & 1\\0 & 0 & 0 & 0\end{pmatrix}$\\[6pt]
16 & \catcodeword{1210|-} & $\begin{pmatrix}2 - 2 \mathrm{i} & - \mathrm{i} & - 6 \mathrm{i} & 9 - 12 \mathrm{i}\\-8 & -2 + 2 \mathrm{i} & 15 + 12 \mathrm{i} & 12 + 6 \mathrm{i}\\0 & 0 & 0 & - 9 \mathrm{i}\\0 & 0 & 0 & 0\end{pmatrix}$\\[6pt]
17 & \catcodeword{1220|-} & $\begin{pmatrix}0 & 1 & - \mathrm{i} & -1\\0 & 0 & -1 & \mathrm{i}\\0 & 0 & 0 & 0\\0 & 0 & -1 & 0\end{pmatrix}$\\[6pt]
18 & \catcodeword{3010|-} & $\begin{pmatrix}- \mathrm{i} & 39 & 19 \mathrm{i} & \mathrm{i}\\41 & \mathrm{i} & -1 & -21\\- 21 \mathrm{i} & 1 & \mathrm{i} & 37 \mathrm{i}\\\mathrm{i} & -19 & - 43 \mathrm{i} & - \mathrm{i}\end{pmatrix}$\\[6pt]
19 & \catcodeword{3030|-} & $\begin{pmatrix}-30 & 0 & \mathrm{i} & \mathrm{i}\\0 & -10 & \mathrm{i} & -1\\\mathrm{i} & \mathrm{i} & 10 & 0\\\mathrm{i} & 1 & 0 & 30\end{pmatrix}$\\[6pt]
20 & \catcodeword{3210|-} & $\begin{pmatrix}1 - 4 \mathrm{i} & - 2 \mathrm{i} & 2 \mathrm{i} & -2 + 4 \mathrm{i}\\-2 + 32 \mathrm{i} & 4 \mathrm{i} & -4 - 4 \mathrm{i} & -4 - 2 \mathrm{i}\\2 + 2 \mathrm{i} & -5 & 8 - 4 \mathrm{i} & 30 - 4 \mathrm{i}\\-6 & 0 & 2 \mathrm{i} & -7 + 4 \mathrm{i}\end{pmatrix}$\\[6pt]
21 & \catcodeword{3230|-} & $\begin{pmatrix}30 & 1 & 0 & \mathrm{i}\\-1 & -10 & \mathrm{i} & 0\\0 & \mathrm{i} & 10 & 1 + \mathrm{i}\\\mathrm{i} & 0 & -1 + \mathrm{i} & -30\end{pmatrix}$\\[6pt]
\end{longtable}\endgroup

\paragraph{Spectral and compact-symmetry certificates.}
Use the matched-pair spaces of
\eqref{eq:small-catalogue-compact-ranks}, now on $M_4(\C)$,
and the real spaces $\mathfrak E,\mathfrak E_s,\mathfrak O$ defined
there with $M_3(\R)$ replaced by $M_4(\R)$.
Each of the twenty-one matrices in \cref{tab:four-signed-witnesses}
is unitarily irreducible, so $d=1$ for this table. Other codes
that first occur at four may have reducible representatives, such as
$\wmat{002S|S}$ in \eqref{eq:gi-ej-four}.
The following exact table gives $d_E,d_J,d_O,d_U$; in every row
$d_{E_s}=0$, so orthogonal-parity PT is excluded. A $-$ in the
square column means $d_U=0$. A negative sign is the sign of
$\tr(LL^*)$ for a nonzero matched antiunitary intertwiner $L$.
It certifies membership in $\UA\setminus\US$ by
\cref{cor:four-quaternion-compact-test}. The integer $r$ is the number
of distinct real roots of the characteristic polynomial.

\begingroup\footnotesize
\setlength{\tabcolsep}{4pt}\renewcommand{\arraystretch}{1.15}
\begin{longtable}{@{}clrrrrcc@{}}
\caption{Characteristic polynomials and symmetry tests for the four-dimensional
witnesses in \cref{tab:four-signed-witnesses}.}
\label{tab:four-witness-tests}\\
\toprule $k$ & $\chi_{W_k}(t)$ & $d_E$ & $d_J$ & $d_O$ & $d_U$ & Square & $r$\\\midrule\endfirsthead
\toprule $k$ & $\chi_{W_k}(t)$ & $d_E$ & $d_J$ & $d_O$ & $d_U$ & Square & $r$\\\midrule\endhead
\bottomrule\endfoot
1 & $t^{4} + 104 t^{2} + 432$ & 0 & 1 & 0 & 0 & $-$ & 0\\
2 & $t^{4} + 2 t^{2} - 8 t + 21$ & 0 & 1 & 0 & 1 & $-1$ & 0\\
3 & $t^{4} + 26 t^{2} + 27$ & 0 & 1 & 1 & 0 & $-$ & 0\\
4 & $\left(t^{2} - t + 19\right) \left(t^{2} - t + 69\right)$ & 0 & 1 & 1 & 1 & $-1$ & 0\\
5 & $t^{4} - 2 t^{3} + 2 t^{2} + 8 t + 4$ & 1 & 1 & 0 & 0 & $-$ & 0\\
6 & $t^{4} + 2 t^{3} + 2 t^{2} + 1$ & 1 & 1 & 0 & 1 & $-1$ & 0\\
7 & $\left(t^{2} - t + 9\right) \left(t^{2} + t + 27\right)$ & 1 & 1 & 1 & 0 & $-$ & 0\\
8 & $t^{4} + 6 t^{2} - 4 t + 7$ & 1 & 1 & 1 & 1 & $-1$ & 0\\
9 & $t^{4} - 2 t^{3} - 2 t + 9$ & 1 & 1 & 1 & 1 & $-1$ & 0\\
10 & $t^{4} + 482 t^{2} + 1704 t + 52101$ & 1 & 1 & 0 & 0 & $-$ & 0\\
11 & $t^{4} + 6 t^{2} + 10$ & 2 & 1 & 0 & 1 & $-1$ & 0\\
12 & $t^{4} + 20$ & 2 & 1 & 1 & 0 & $-$ & 0\\
13 & $t^{4} + 20$ & 2 & 1 & 1 & 1 & $-1$ & 0\\
14 & $t^{4}$ & 0 & 1 & 0 & 0 & $-$ & 1\\
15 & $t^{4}$ & 3 & 1 & 1 & 0 & $-$ & 1\\
16 & $t^{4}$ & 1 & 1 & 0 & 0 & $-$ & 1\\
17 & $t^{4}$ & 3 & 1 & 1 & 0 & $-$ & 1\\
18 & $t^{4} - 3984 t^{2} + 1414432$ & 0 & 1 & 0 & 0 & $-$ & 4\\
19 & $t^{4} - 996 t^{2} + 88402$ & 0 & 1 & 1 & 0 & $-$ & 4\\
20 & $t^{4} - 2 t^{3} - 123 t^{2} - 168 t + 1296$ & 1 & 1 & 0 & 0 & $-$ & 4\\
21 & $t^{4} - 995 t^{2} - 20 t + 88105$ & 1 & 1 & 1 & 0 & $-$ & 4\\
\end{longtable}\endgroup
In rows 1--13 the characteristic polynomial has nonreal roots
and $s=0$. Rows 14--17 have $\chi_A=t^4$ and $\rank A=3$.
There is a single Jordan block of size four, so $s=1$.
For rows 18--21 Sturm's rule gives four distinct real roots
as recorded in the last column. The diagonal metric test gives
$s=3$ in all four rows. Transpose symmetry can be read directly
from the entries.

In each of these twenty-one rows $d_J=d=1$ proves membership in
$\mathcal J$. The matched real orthogonal space has an invertible
member whenever $d_O=1$, by the determinant-polynomial test.
Thus $d_O=0$ gives $j=1$ and $d_O=1$ gives $j\in\{2,3\}$.
The $d_U=0$ rows have $u=0$. Every $d_U=1$ row has negative
normalized square, so $u\in\{1,\cirdepth\}$. Testing for a
symmetric real adjoint witness and a real antiunitary coefficient
resolves these alternatives as in \cref{sec:five-slot-verification}.

\paragraph{Exact real-parity checks.}
For $e=0$, the real intertwiner space is zero except in row 15.
In that row its determinant polynomial vanishes identically, despite
$d_E=3$. For $e=1$ the space is one-dimensional. A real basis
matrix $S_0$ has $S_0^2=-\gamma I$ for some $\gamma>0$,
so invertible intertwiners exist but no real multiple can square to
$I$. For every $e=2$ row an invertible real intertwiner whose square
is positive scalar, or an explicit real involution, exists, whereas
$\mathfrak E_s=0$. This proves strictly oblique PT membership.
The following details make these claims reproducible by real row
reduction rather than by a numerical feasibility test.
\[k=5:\quad S_0=\begin{pmatrix}1 & -2 & 0 & 0\\1 & -1 & 0 & 0\\0 & 0 & 0 & -1\\0 & 0 & 1 & 0\end{pmatrix},\qquad S_0^2=-I.\]
\[k\in\{6,8,9\}:\quad S_0=\begin{pmatrix}0 & 1 & 0 & 0\\-1 & 0 & 0 & 0\\0 & 0 & 0 & 1\\0 & 0 & -1 & 0\end{pmatrix},\qquad S_0^2=-I.\]
\[k=7:\quad S_0=\begin{pmatrix}2 & 3 & 0 & 0\\-3 & -2 & 0 & 0\\0 & 0 & 2 & 3\\0 & 0 & -3 & -2\end{pmatrix},\qquad S_0^2=-5I.\]
\[k\in\{10,16,20\}:\quad S_0=\begin{pmatrix}1 & 0 & 0 & 0\\-4 & -1 & 0 & 0\\0 & 0 & -1 & -4\\0 & 0 & 0 & 1\end{pmatrix},\qquad \mathcal P=S_0.\]
\[k=11:\quad S_0=\begin{pmatrix}1 & 0 & 0 & 0\\0 & 1 & 0 & 0\\1 & 1 & -1 & 0\\-1 & 1 & 0 & -1\end{pmatrix},\qquad \mathcal P=S_0.\]
\[k=12:\quad S_0=\begin{pmatrix}1 & 0 & 0 & 0\\-2 & -2 & -1 & 2\\2 & -1 & -2 & 2\\0 & -2 & -2 & 3\end{pmatrix},\qquad \mathcal P=S_0.\]
\[k=13:\quad S_0=\begin{pmatrix}1 & 2 & -1 & 1\\-2 & -1 & 1 & 1\\-2 & 2 & 0 & 3\\2 & 2 & -1 & 0\end{pmatrix},\qquad \mathcal P=S_0.\]
\[k=17:\quad S_0=\begin{pmatrix}1 & 0 & 1 & 1\\0 & 1 & -1 & -2\\0 & 0 & -1 & 0\\0 & 0 & 0 & -1\end{pmatrix},\qquad \mathcal P=S_0.\]
\[k=21:\quad S_0=\begin{pmatrix}20 & 1 & 0 & 0\\-1 & -20 & 0 & 0\\0 & 0 & 20 & 1\\0 & 0 & -1 & -20\end{pmatrix},\qquad \mathcal P=S_0/\sqrt{399}.\]
For row 15, a basis parameterization is
\[\begin{pmatrix}0 & c & b & a\\0 & 0 & c & b\\0 & 0 & 0 & c\\0 & 0 & 0 & 0\end{pmatrix},\qquad a,b,c\in\R,\qquad\det S=0.\]
All real-space determinant tests, compact-space dimensions,
antiunitary square signs, square-free polynomial tests, and parity
identities above are exact. The supplementary script
\texttt{anc/\allowbreak four\_dimensional\_catalogue.py} checks the
twenty-one displayed matrices using rational and algebraic arithmetic.

\subsection[Real parity and a real symmetric adjoint witness in the same basis]{Real parity and a real symmetric adjoint witness in one orthonormal basis}
\Cref{lem:unitary-real-parity-form} supplies real parity in some
orthonormal basis for every $A\in\GG$. The size-eight constructions
for $\mathcal J$ require a symmetric orthogonal adjoint witness
in that same basis. To obtain both structures simultaneously
we combine the canonical form for a selfadjoint pair \cite{GLR}
with the polar construction for the coninvolution in
\cref{lem:unitary-real-parity-form} \cite{HornSergeichukUnitary}.
\begin{lemma}[Joint real parity and symmetric orthogonal adjoint witness]
\label{lem:joint-unitary-PT-JO}
Every $A\in\mathcal J$ is unitarily similar to a matrix in
$\PP\cap\JS$. One can choose the adjoint witness real, symmetric
and orthogonal. Consequently
\begin{equation}
 \boxed{\mathcal J
   =\bigcup_{V\in U(n)}V(\PP\cap\JS)V^\dagger
   =\bigcup_{V\in U(n)}V(\PP\cap\JO)V^\dagger.}
 \label{eq:joint-unitary-PT-JO}
\end{equation}
The change of basis preserves the Jordan form and membership
in each of $\UA$ and $\US$.
\end{lemma}
\begin{proof}
Choose a Hermitian involutory metric $O$ for $A$. First unitarily
diagonalize it, so $O$ is real and $A^\dagger O=OA$.
The classical canonical form of the selfadjoint pair $(A,O)$
\cite[Theorem~5.1.1]{GLR} gives a basis in which $A$ and the Gram
matrix of $O$ are both real. For clarity, at a real eigenvalue the
canonical blocks are $J_m(a)$ and $\pm F_m$. A nonreal pair has
matrix $\diag(J_m(a+\mathrm{i}b),J_m(a-\mathrm{i}b))$ and Gram
matrix $\left(\begin{smallmatrix}0&F_m\\F_m&0\end{smallmatrix}\right)$.
The unitary block
\[
 2^{-1/2}\begin{pmatrix}I_m&\mathrm{i}I_m\\I_m&-\mathrm{i}I_m\end{pmatrix}
\]
turns these into the real pair
\[
 \begin{pmatrix}J_m(a)&-bI_m\\bI_m&J_m(a)\end{pmatrix},
 \qquad\diag(F_m,-F_m).
\]
Hence there is a commuting antilinear involution $C=SK$ satisfying
$S^\dagger OS=O$. This is coefficient conjugation in that canonical
real basis, transported back. The compatibility follows because the
transported Gram matrix was real.

Write the polar decomposition $S=HU$, with $H>0$ and $U$ unitary,
and put $J=UK$. The involution equation gives $J^2=I$ and
$JHJ=H^{-1}$. Since $O$ is real and $S^\dagger OS=O$,
\[
 OSO=(S^\dagger)^{-1},\qquad OHO=H^{-1},\qquad OUO=U.
\]
Thus $O$ commutes with the conjugation $J$.
The antiunitary $OJ$ is an involution preserving every eigenspace
of $H$. For each $r>1$, choose an orthonormal basis $v_j$ of the
$r$ eigenspace fixed by $OJ$. Then $Jv_j=Ov_j$ form an orthonormal
basis of the $r^{-1}$ eigenspace. On each paired basis $(v_j,Jv_j)$,
the coefficients of $C$ and the matrix of $O$ are respectively
\[
 \begin{pmatrix}0&r\\r^{-1}&0\end{pmatrix},\qquad
 \begin{pmatrix}0&1\\1&0\end{pmatrix}.
\]
On the $1$ eigenspace of $H$, choose $J$-real orthonormal eigenvectors
of the commuting Hermitian involution $O$. There $C$ has coefficient
$I$ and $O$ is diagonal with entries $\pm1$. Thus the coefficient
of $C$ is a direct sum of real involutions. The transformed $O$
is a direct sum of real exchange blocks and signs. In particular
$O^{\mathsf T}=O$ and $O^2=I$, so this one matrix witnesses both
$\JS$ and $\JO$. The transformed $A$ belongs to $\PP\cap\JS$.
Taking unitary orbits and using
$\JS\subseteq\JO\subseteq\mathcal J$ and the unitary invariance of
$\mathcal J$ proves both equalities.

Under $A'=V^\dagger AV$, an antiunitary coefficient $U$
becomes $U'=V^\dagger UV^*$. Then $A'U'=U'(A')^*$ and
$U'(U')^*=V^\dagger UU^*V$. This proves the claims for
$\UA$ and $\US$ in both directions. Reality of the coefficient
depends on the basis. The examples in \eqref{eq:simple-eight-ten}
show that even membership in $\UO$ can change.
\end{proof}

\paragraph{Paired-family notation.}
In the constructions below, an index $\alpha\in\{\mathrm q,\mathrm d\}$
selects the quasi-Hermitian or defective member. Thus
$A_{\mathrm q}:=\wmat{313O|B}$ and
$A_{\mathrm d}:=\wmat{113O|B}$; the families $B_{6,\alpha}$,
$R_{6,\alpha}$, $P_{6,\alpha}$, $C_{8,\alpha}$ and $T_{8,\alpha}$
are the corresponding pairs in \cref{sec:witness-reverse-index}.
These local family names retain one formula for both spectral types;
the individual representatives carry their exact five-digit codes.

\subsection{Seeds in dimensions six and eight}
\label{sec:general-signed-seeds}
The next constructions isolate changes in the adjoint and
antiunitary tests while controlling the spectral type.

\paragraph{Lower bounds for the additional seeds.}
The three nonreal examples have $j=0$ and lie in $\UA\setminus\US$.
\Cref{prop:quaternion-adjoint-through-five} excludes these combinations
through size five. The six real-spectrum regions have $e=1$, so
\cref{cor:ER-real-collapse} likewise excludes them through five.
Thus all nine require size at least six.
The two complex-symmetric and two PT examples at size eight
have real spectrum and belong to $\UA\setminus\US$. Hence
\cref{prop:real-spectrum-unitary-square-gap} rules them out
through size seven. The Hermitian example with $e=1$ also
requires eight by \cref{thm:ER-H-seven-collapse}.
We now give witnesses attaining these bounds.

\paragraph{Size six: three nonreal antiunitary seeds.}
Reuse $\wmat{010O|-}$, defined and verified in
\cref{ex:UA-six-outside-J,eq:general-K6}. Two further seeds follow by
changes of coordinates.
\label{sec:six-antiunitary-variants}
For $D=\diag(1,\mathrm{i},1,1,1,1)$, set
$\wmat{0001|-}=D\wmat{010O|-}D^\dagger$. Its real intertwiner space is zero;
its code is \wcode{0001|-}. Finally apply the existing unitary
real-parity construction of \cref{lem:unitary-real-parity-form}
to $\wmat{010O|-}$, choosing the basis in
\cref{sec:five-slot-verification}. Denote the result by $\wmat{020O|-}$.
It is in $\PP$, remains outside $\mathcal J$ and $\US$, and therefore
cannot be in $\PTO$ or $\CSym$. Its code is \wcode{020O|-}.
Their spectra are nonreal: real-spectrum members of
$\UA\setminus\US$ do not exist below eight.

\paragraph{Size six: six real-spectrum codes.}
Use $\wmat{313B|B},\wmat{213B|B}$ from
\eqref{eq:ER-shared-six-witnesses}. The real intertwiner calculation
gives $e=1$, and the symmetric orthogonal witness $\eta_6$ gives
$j=3$. Their spectral depths are $3$ and $2$, respectively, by
the diagonal metric test and the factor at zero in the minimal
polynomial. Their exact matched-space dimensions are
\[
 (d,d_J,d_U)=(2,2,2)
\]
for both. Thus they belong to $\UA$, and the real-spectrum collapse
through seven puts them in $\US$. Their codes are \wcode{313B|B}
and \wcode{213B|B}. They cannot be complex symmetric, since
complex symmetry together with $\US$ would supply PT.

Define the real matrices
\[
 R=I_6+E_{26},\qquad
 P=I_6+\frac{2}{15}(E_{11}+E_{44})
             +\frac{8}{15}(E_{14}+E_{41}),
\]
and set
\[
 R_{6,\alpha}=RB_{6,\alpha}R^{-1},\qquad
 P_{6,\alpha}=PB_{6,\alpha}P^{-1},\qquad \alpha\in\{\mathrm q,\mathrm d\}.
\]
Real similarity preserves $e=1$ and spectral type. Exact matched-space
dimensions of $R_{6,\alpha}$ are $(1,0,0)$, so their codes are
\wcode{3100|-},\wcode{2100|-}. For $P_{6,\alpha}$ they are $(1,1,0)$.
Moreover $P^{\mathsf T}\eta_6P=\eta_6$, where
$\eta_6=\diag(I_3,-I_3)$, so the real orthogonal adjoint witness
$\eta_6$ is retained. These codes are \wcode{3130|-},\wcode{2130|-}.
These constructions attain the previously established lower bound
six for all nine regions, so their minimum size is exactly six.

\paragraph{Size eight: symmetric square-gap seeds.}
Let $\wmat{313O|B},\wmat{113O|B}$ be the existing real-spectrum
square-gap witnesses of \cref{thm:adjoint-antiunitary-eight}.
Their real orthogonal adjoint involutions $O_\alpha$ and real
negative-square antiunitary coefficients $S_\alpha$ anticommute.
Put
\[
 F_\alpha=S_\alpha O_\alpha,\qquad
 V_\alpha=\frac{I+F_\alpha}{2}
           +\mathrm{i}\frac{I-F_\alpha}{2},\qquad
 C_{8,\alpha}=V_\alpha^\dagger A_\alpha V_\alpha.
\]
Then $F_\alpha$ is real symmetric orthogonal and
$A_\alpha F_\alpha=F_\alpha A_\alpha^{\mathsf T}$.
Also $V_\alpha$ is symmetric unitary and
$V_\alpha V_\alpha^{\mathsf T}=F_\alpha$.
It follows that $C_{8,\alpha}^{\mathsf T}=C_{8,\alpha}$.
The two matrices retain their Jordan forms and remain in
$\UA\setminus\US$. For a complex-symmetric matrix the adjoint and
conjugate agree, so the unitary adjoint and antiunitary tests
coincide. The real orthogonal and symmetric tests in
\cref{sec:five-slot-verification} give $e=1$, $j=2$,
$u=\cirdepth$ and $v=3$. The codes are \wcode{312O|3} and
\wcode{112O|3}.

\paragraph{Size eight: PT and Hermitian seeds.}
Apply \cref{lem:joint-unitary-PT-JO} to $A_\alpha$ and denote its
output by $T_{8,\alpha}$, with the choices specified in
\cref{sec:five-slot-verification}. It remains in $\UA\setminus\US$,
so it cannot be in $\PTO$. It also cannot be complex symmetric,
because complex-symmetric PT implies $\US$.
Its codes are exactly \wcode{323O|B},\wcode{123O|B}.
For the Hermitian seed, reuse $\wmat{513B|B}$ and its complete
verification in \cref{ex:ER-H-eight}.
These five seeds attain their previously established lower bound,
so each has sharp minimum eight.

\subsection{Further sharp witnesses in dimensions six and eight}
\label{sec:sharp-minimum-dimensions}
We construct six further examples at size six and sixteen at
size eight. For each group we first recall the lower bound and
then verify the matrices attaining it.

\paragraph{How the certificates prove exclusions.}
Use the dimensions $(d,d_E,d_J,d_O,d_U)$ of the matched spaces
defined in \cref{sec:low-dimensional-signed-catalogue}, with the
matrix size changed as appropriate. The coefficient matrices have
rational or Gaussian-rational entries. They are reduced modulo
$p=65537$, with $\mathrm{i}\mapsto256$; indeed $256^2=-1\pmod p$.
Every denominator used in a certificate is invertible modulo $p$.
A nonzero minor modulo $p$ is nonzero over $\mathbb Q$ or $\mathbb Q(\mathrm{i})$,
so the modular rank is a rigorous lower bound for the exact rank.
Full rank therefore proves a zero intertwiner space. For the
nonzero spaces below, the construction supplies the matching lower
bound on nullity, so the reported dimensions are exact as well.
No floating-point rank is used in this argument.

The formulas below specify the matrices and basis choices. The script
\texttt{anc/\allowbreak minimum\_\allowbreak dimension\_\allowbreak certificates.py}
constructs and checks sixteen of
the twenty-two transformations, six at size six and ten at size eight.
For the remaining six size-eight cases it records the codes established
by the analytic arguments below. Its internal order
is $(d,d_J,d_U,d_E,d_O)$, while the tables in the text use
$(d,d_E,d_J,d_O,d_U)$. We write $Z_\alpha(e,j,u)$ for the
matrix constructed with the indicated exact coordinates.
The index $\alpha$ distinguishes the defective and
quasi-Hermitian choices. The accompanying codes record $s$ and
$v$ as well. \Cref{tab:general-signed-ledger} specifies the
selection whose minimum each example attains.

\subsubsection{Six further witnesses of minimum size six}
Each selection requires real spectrum and $e=1$. The equality
$\EE\cap\RR=\PP\cap\RR$ through five in
\cref{cor:ER-real-collapse} therefore supplies
the common lower bound six. We construct each case at that size.

Continue to use $B_{6,\alpha}$, $\eta_6$ and $S_6=
\left(\begin{smallmatrix}0&I_3\\-I_3&0\end{smallmatrix}\right)$.
The defective matrices have $s=2$ because their minimal
polynomial is $t^2(t-2)$. The quasi-Hermitian matrices have
$s=3$ by the diagonal metric test in
\cref{sec:five-slot-verification}. Define
\[
 U_6=I_6-\frac25(E_{11}+E_{44})
              +\frac{4\mathrm{i}}5(E_{14}+E_{41}),\qquad
 R_6=I_6+\frac{2}{15}(E_{11}+E_{44})
              +\frac{8}{15}(E_{14}+E_{41}).
\]
The nontrivial $2\times2$ blocks are respectively
$\frac15\left(\begin{smallmatrix}3&4\mathrm{i}\\4\mathrm{i}&3\end{smallmatrix}\right)$
and $\frac1{15}\left(\begin{smallmatrix}17&8\\8&17\end{smallmatrix}\right)$.
They give
\[
 U_6^\dagger U_6=I,\quad U_6S_6=S_6U_6^*,\quad
 R_6^{\mathsf T}\eta_6R_6=\eta_6,\quad R_6U_6=U_6R_6.
\]
For each $\alpha\in\{\mathrm d,\mathrm q\}$ set
\begin{align*}
 Z_\alpha(1,1,\bothdepth)&=U_6B_{6,\alpha}U_6^\dagger,\\
 Z_\alpha(1,1,0)&=R_6U_6B_{6,\alpha}U_6^\dagger R_6^{-1}.
\end{align*}
Their exact dimension tuples are
\[
 \begin{array}{c|ccccc}
 \text{Exact codes }(\mathrm d,\mathrm q)&d&d_E&d_J&d_O&d_U\\\hline
 \catcodeword{211B|S},\ \catcodeword{311B|S}&2&1&2&0&2\\
 \catcodeword{2110|-},\ \catcodeword{3110|-}&1&1&1&0&0
 
\end{array}
\]
For the first row, unitary similarity preserves $\mathcal J$ and
$\US$, and it preserves the real negative-square witness $S_6$.
Since $d_E=1$, all real conjugation intertwiners are real multiples
of $S_6$; no involution exists. The vanishing orthogonal matched
space excludes $\JO$, proving the first code.

For the second row, real similarity preserves spectral type and
membership in $\EE\setminus\PP$. The Hermitian unitary metric
$G=U_6\eta_6U_6^\dagger$ is preserved by $R_6$, since $R_6$ commutes
with $U_6$ and is an $\eta_6$-isometry. Hence $\mathcal J$ is
retained. The two zero matched spaces exclude $\UA$ and $\JO$.
This proves the second code.

For the remaining two regions, a diagonal scaling suffices:
\begin{equation}
 F=I_6+E_{11}+E_{44}=\diag(2,1,1,2,1,1),\qquad
 Z_\alpha(1,0,\bothdepth)
       =FB_{6,\alpha}F^{-1}.
 \label{eq:simple-six-102}
\end{equation}
Because $F$ is real, similarity preserves spectral type and
$\EE\setminus\PP$. More specifically, $FS_6=S_6F$, so
\[
 (FB_{6,\alpha}F^{-1})S_6
     =S_6(FB_{6,\alpha}F^{-1})^*.
\]
The coefficient $S_6$ is still real orthogonal and squares to $-I$.
Thus both matrices lie in $\UA$. Their real spectrum and size six
put them in $\US$ by
\cref{prop:real-spectrum-unitary-square-gap}; one need not construct
a separate symmetric unitary coefficient. Exact elimination gives
\[
 (d,d_E,d_J,d_O,d_U)=(2,1,0,0,2).
\]
The lower bound $d\geq2$ also follows structurally: composing the
retained square-$-I$ antiunitary with a commuting antiunitary
involution gives a nonscalar commuting unitary. Once an antiunitary
exists, its matched space has dimension $d$, so $d_U=2$ as well.
In particular $d_J=0$ excludes $\mathcal J$, while $d_E=1$ agrees
with the already known real intertwiner line, now still $\R S_6$.
This proves codes \wcode{210B|-} and \wcode{310B|-}.
Complex symmetry is impossible: together with $\US$ it would force
PT, contradicting $e=1$.

These two matrices have the same codes as the
Gaussian-integer witnesses $\wmat{210B|-},\wmat{310B|-}$
in \cref{prop:ER-six-separations}. The index $\mathrm c$ distinguishes
the present uniform construction from those earlier matrices.
All six constructions attain the common lower bound, so their
minimum dimension is exactly six.

\subsubsection{Sixteen further witnesses of minimum size eight}
Every case here has real spectrum and lies in $\UA\setminus\US$.
The established square-gap theorem therefore supplies the common
lower bound eight. It remains to realize each region at eight.

\paragraph{An irreducible seed outside the adjoint class.}
For $t=0,1$, define
\[
 W(t)=\begin{pmatrix}
 tI_2&I_2&\mathrm{i}Z&0\\
 0&2tI_2&I_2&J_0\\
 0&0&3tI_2&2I_2\\
 0&0&0&4tI_2
 \end{pmatrix},\qquad
 W_{\mathrm d}=W(0),\quad W_{\mathrm q}=W(1).
\]
The modification from the earlier triangular witnesses is the
last leading block $2I_2$. The spectral arguments are unchanged:
$W_{\mathrm d}$ is nilpotent with two size-four Jordan blocks,
and $W_{\mathrm q}$ has four distinct real eigenvalues, each with
a two-dimensional eigenspace. Both commute with
$(I_4\otimes J_0)K$. A commuting antiunitary preserves the
spectral flag for $t=1$ and the kernel flag for $t=0$. By isometry
it is block diagonal on the four consecutive coordinate pairs.
The three nonzero scalar leading blocks force its four coefficients
to agree, while the two longer blocks require anticommutation
with $Z$ and commutation with $J_0$. Hence the coefficient is
$cJ_0$, and every such antiunitary squares to $-I$.
The same flag calculation for commuting unitaries makes the joint
commutant scalar. Exact matched dimensions are $(d,d_J,d_U)=(1,0,1)$
for both seeds, so neither lies in $\mathcal J$.

\paragraph{Ten elementary unitary constructions.}
The ten changes of coordinates can all be built from one phase and
one two-coordinate rotation. With $1\leq a<b\leq8$, set
\begin{equation}
 \begin{gathered}
 \zeta=\frac{3+4\mathrm i}{5},\qquad
 D_a=I_8+(\zeta-1)E_{aa},\\
 V_{ab}=I_8-\frac25(E_{aa}+E_{bb})
                   +\frac{4\mathrm i}{5}(E_{ab}+E_{ba}).
 \end{gathered}
 \label{eq:simple-eight-elementary}
\end{equation}
Both are unitary: $|\zeta|=1$, and the nontrivial block of $V_{ab}$
is $\frac15\left(\begin{smallmatrix}3&4\mathrm i\\4\mathrm i&3\end{smallmatrix}\right)$.
The factors in each product below act on disjoint coordinates, so
they commute.

For each row, choose the transformation $U_\alpha$ from the column
$\alpha=\mathrm d,\mathrm q$, and put
\begin{equation}
 Z_\alpha(e,j,u)
   =\begin{cases}
      U_\alpha W_\alpha U_\alpha^\dagger,&j=0,\\
      U_\alpha A_\alpha U_\alpha^\dagger,&j=1,3.
     \end{cases}
 \label{eq:simple-eight-ten}
\end{equation}
Here $A_{\mathrm d},A_{\mathrm q}$ are the already proved
adjoint--antiunitary seeds of
\cref{thm:adjoint-antiunitary-eight}, and $W_\alpha$ is the seed
just displayed. Each row specifies the same $e,j,u$ for both
choices of $\alpha$.
\begin{center}
\renewcommand{\arraystretch}{1.18}
\begin{tabular}{@{}cccll@{}}
\toprule $e$ & $j$ & $u$ & $U_{\mathrm d}$ & $U_{\mathrm q}$\\\midrule
$0$ & $0$ & $1$ & $V_{13}V_{24}$ & $V_{14}$\\
$0$ & $1$ & $1$ & $V_{13}V_{24}$ & $V_{16}$\\
$0$ & $3$ & $1$ & $V_{17}V_{28}$ & $D_1$\\
$1$ & $0$ & $\cirdepth$ & $V_{14}V_{23}$ & $D_3D_4^\dagger$\\
$1$ & $1$ & $\cirdepth$ & $V_{13}V_{24}^\dagger$ & $V_{15}$\\\bottomrule
\end{tabular}
\end{center}
Their exact dimension tuples, the same for both spectral types, are
\[
 \begin{array}{c|ccccc}
 \text{Exact codes }(\mathrm d,\mathrm q)&d&d_E&d_J&d_O&d_U\\\hline
 \catcodeword{1001|-},\ \catcodeword{3001|-}&1&0&0&0&1\\
 \catcodeword{1011|S},\ \catcodeword{3011|S}&1&0&1&0&1\\
 \catcodeword{1031|S},\ \catcodeword{3031|S}&1&0&1&1&1\\
 \catcodeword{110O|-},\ \catcodeword{310O|-}&1&1&0&0&1\\
 \catcodeword{111O|S},\ \catcodeword{311O|S}&1&1&1&0&1
 \end{array}
\]

\emph{Preserved memberships.}
Unitary similarity preserves the Jordan form and membership in
each of $\mathcal J,\UA,\US$ by the transport of the witnesses.
Thus every row remains in $\UA\setminus\US$. The real orthogonal
test requires a separate check. For the $e=1$ rows write
\[
 S_{\mathrm d}=I_4\otimes J_0,\qquad
 S_{\mathrm q}=\begin{pmatrix}0&I_4\\-I_4&0\end{pmatrix}.
\]
The relevant coefficient is $S_{\mathrm d}$ for both $W_\alpha$
and for $A_{\mathrm d}$, and $S_{\mathrm q}$ for $A_{\mathrm q}$.
Direct multiplication of the two-coordinate blocks gives
$U_\alpha S=S U_\alpha^*$. Thus the original real orthogonal
negative-square coefficient remains a symmetry.
For $j=3$, the respective original adjoint coefficients are
\[
 O_{\mathrm d}=F_4\otimes\frac{Z-W}{\sqrt2},\qquad
 O_{\mathrm q}=\diag(I_4,-I_4),
\]
where $F_4$ reverses the four block coordinates and
$Z=\diag(1,-1)$, $W=\left(\begin{smallmatrix}0&1\\1&0\end{smallmatrix}\right)$.
The transformations $V_{17}V_{28}$ and $D_1$ commute with
$O_{\mathrm d}$ and $O_{\mathrm q}$, respectively. Hence the
real symmetric orthogonal adjoint coefficient is retained, giving $j=3$.

\emph{Exclusions.}
In the $e=0$ rows the real conjugation equations have rank $64$,
so every real intertwiner is zero. In the $e=1$ rows their rank is
$63$; the retained negative-square coefficient spans the real
kernel and excludes every real involution.
These ranks are certified exactly by the printed-formula checker.
In particular $e=0$ excludes $\UO$, giving $u=1$, whereas the
retained orthogonal coefficient gives $u=\cirdepth$ for $e=1$.
For example, $D_1 A_{\mathrm q}D_1^\dagger$ has code
$\wcode{3031|S}$, while $A_{\mathrm q}$ has code $\wcode{313O|B}$.
The loss of $\UO$ is visible in the fourth slot.

There is also a short direct check of the $j=1$ exclusions.
The adjoint seeds have a one-dimensional matched adjoint space,
and this property is preserved by unitary similarity. Thus every
unitary adjoint implementer is a phase multiple of
$O'=U_\alpha O_\alpha U_\alpha^\dagger$.
For either defective $j=1$ transformation,
\[
 O'_{17}=\frac{3}{5\sqrt2},\qquad
 O'_{15}=\frac{4\mathrm i}{5\sqrt2}.
\]
For the diagonalizable transformations $V_{1b}$, with $b=6$ or $5$,
\[
 O'_{11}=-\frac7{25},\qquad O'_{1b}=-\frac{24\mathrm i}{25}.
\]
Each pair contains a nonzero real entry and a nonzero purely
imaginary entry. No scalar phase makes both real, excluding
$\JO$. The $j=0$ exclusions follow from the corresponding
seed's exclusion from $\mathcal J$.
Finally, suppose one of the ten matrices were complex symmetric.
At $j=0$ membership in $\UA$ would imply $\mathcal J$.
At $j=1$ the symmetric-matrix identities would give $\JO$.
At $j=3$ we have $e=0$, but $\JO$ would give $\EE$.
Each conclusion contradicts the corresponding row by
\cref{prop:expanded-intersection-identities,eq:ER-symmetric-identity}.
This proves the stated exclusions in both spectral families.

\paragraph{The two $e=1,j=3$ cases.}
Take $Z_\alpha(1,3,\cirdepth)=A_\alpha$ itself.
For $\wmat{313O|B}$, the real intertwiner space has dimension one,
spanned by its real negative-square coefficient; thus $e=1$.
For $\wmat{113O|B}$, its real part is $N_4\otimes I_2$.
Every real commuting matrix is upper block Toeplitz, with common
diagonal block $R_0$. Anticommutation with the imaginary blocks
in positions $13$ and $24$ gives
\[
 R_0W=-WR_0,\qquad R_0Z=-ZR_0,\qquad R_0=bJ_0.
\]
A real involution would require $R_0^2=I_2$, contradicting
$R_0^2=-b^2I_2$. The existing negative-square witness is invertible,
so again $e=1$. Both seeds have $j=3$ and $u=\cirdepth$.
They are nonsymmetric directly from their displayed formulas.

\paragraph{The two $e=2,j=0$ cases.}
Apply the unitary real-parity form of
\cref{lem:unitary-real-parity-form} to $W_\alpha$ with the basis
chosen in \cref{sec:five-slot-verification}. Call the result
$Z_\alpha(2,0,\cirdepth)$. It lies in $\PP$, stays outside
$\mathcal J$ and $\US$, and therefore is outside $\PTO$ and
$\CSym$. Its spectral type is unchanged. This gives
\wcode{120O|-} and \wcode{320O|-} at size eight.

\paragraph{The two $e=2,j=1$ cases.}
Start with the joint real-parity/orthogonal-adjoint form
$T_{8,\alpha}$ from \cref{lem:joint-unitary-PT-JO}. In its canonical
orthonormal basis, some reciprocal pair has coefficients
\[
 \mathcal P_r=\begin{pmatrix}0&r\\r^{-1}&0\end{pmatrix},\qquad
 O_r=\begin{pmatrix}0&1\\1&0\end{pmatrix},\qquad r>1.
\]
Such a pair must exist: otherwise the commuting involution in that
construction would be antiunitary, contrary to $\US$ exclusion.
On one pair put $D=\diag(\mathrm{e}^{\mathrm{i}\pi/8},\mathrm{e}^{-\mathrm{i}\pi/8})$,
and use the identity on all other coordinates. Define
$Z_\alpha(2,1,1)=D^\dagger T_{8,\alpha}D$.
The conjugation coefficient is unchanged because
$D^\dagger\mathcal P_rD^*=\mathcal P_r$, so real PT persists.
The adjoint metric becomes
\[
 D^\dagger O_rD=
 \begin{pmatrix}0&\mathrm{e}^{-\mathrm{i}\pi/4}\\\mathrm{e}^{\mathrm{i}\pi/4}&0\end{pmatrix}.
\]
The joint commutant is scalar, so the matched adjoint space is
one-dimensional. Every unitary adjoint implementer belongs to this
matched space and is therefore a phase multiple of the transformed
metric. This conclusion does not concern arbitrary, nonunitary
solutions of the single equation $AS=SA^\dagger$. The ratio of the two displayed
nonzero entries is nonreal. No scalar multiple can be real, which
excludes $\JO$. Spectral type and $\UA\setminus\US$ are preserved;
$\PTO$ and complex symmetry are excluded by that square gap.
This proves codes \wcode{1211|S} and \wcode{3211|S} at size eight.

The ten unitary transforms, the two original matrices and the
four matrices obtained by a real-parity basis or a phase change
supply sixteen size-eight witnesses. With the five earlier seeds
they account for the twenty-one size-eight rows of
\cref{tab:general-signed-ledger}. For comparison, $211$ exact codes first occur
at eight by \cref{thm:full-eight-453}. The full interior lists
in \cref{tab:six-full-codes,tab:eight-full-codes} include the
codes inherited from smaller sizes.

\subsubsection{Verification of the five-digit witness positions}
\label{sec:five-slot-verification}
We now complete the five-coordinate checks for the representatives
above. Two matrices can satisfy the same selection and differ in
an unspecified coordinate. The following tests also explain the
basis choices used in the existence proofs.

\paragraph{Explicit matrices.}
For a defective real-spectrum row, $Aq_A(A)=0$ distinguishes
$s=2$ from $s=1$ by \cref{prop:Nzero-test}. For a non-Hermitian
diagonalizable real-spectrum row, propagate the positive ratios
$d_j/d_i=a_{ij}/a_{ji}^*$ along each connected component, checking
the real diagonal, reciprocal support and consistency on every
edge. By \cref{thm:QD-cycles} success gives $s=4$ and failure
gives $s=3$. The remaining five tests use
\[
 \mathcal L_B=\{X:AX=XB,\ A^\dagger X=XB^\dagger\}.
\]
Take the real symmetric part of this solution space for
$B=A^\dagger$ to test $\JS$, and the real solutions for $B=A^*$
to test $\UO$. For $B=A^{\mathsf T}$ take respectively all,
symmetric and real solutions to test $\VT,\VS,\VO$.
For a basis $X_1,\ldots,X_m$ over the indicated field, the test is
$\det(\sum_i t_iX_i)\not\equiv0$. An invertible basis element
already suffices. The matched polar argument in
\cref{tab:matched-tests} then supplies the required isometry.
Check $A=A^{\mathsf T}$ separately, since it takes precedence over
the two frames in the last slot.

For example, for the local witness $\wmat{3000|S}$ the complex
transpose solution space is the line spanned by
\[
 V=\begin{pmatrix}
 1+\mathrm i&-1+\mathrm i&-1\\
 -1+\mathrm i&1&-1+\mathrm i\\
 -1&-1+\mathrm i&1+\mathrm i
 \end{pmatrix}.
\]
Direct substitution gives $VV^\dagger=5I$. The witness is
symmetric and no nonzero multiple is real, so $v=\sqdepth$.
In contrast, $\wmat[\mathrm c]{3000|-}$ has $v=\varnothing$.
The matrices agree in the first four slots and both fail complex
symmetry. Only the transpose test distinguishes their codes.

\paragraph{Hermitian and complex-symmetric seeds.}
For $\wmat{513B|B}$, Hermiticity supplies $\JS,\US,\VS$.
The real orthogonal conjugation coefficient also intertwines
the transpose, since $A^*=A^{\mathsf T}$. Thus both frames
occur in each diamond, and $A^{\mathsf T}\ne A$.
For $C_{8,\alpha}$ we can see the real orthogonal coefficient
directly. Write $P_\pm=(I\pm F_\alpha)/2$. Since
$F_\alpha S_\alpha=-S_\alpha F_\alpha$, we have
$P_\pm S_\alpha=S_\alpha P_\mp$. Thus
\[
 V_\alpha^\dagger S_\alpha V_\alpha^*
  =(P_+-\mathrm i P_-)S_\alpha(P_+-\mathrm i P_-)
  =-\mathrm i S_\alpha .
\]
Multiplying the coefficient by $\mathrm i$ restores the real
orthogonal witness $S_\alpha$. Complex symmetry makes it an
adjoint witness as well. Since $C_{8,\alpha}\notin\US$,
\cref{prop:symmetric-US-parity} excludes $\PP$. A symmetric
unitary adjoint witness would itself put $C_{8,\alpha}$ in $\US$.
Consequently $e=1$, $j=2$ and $u=\cirdepth$.
The defective seed has nilpotency index four, so $s=1$.
A complex-symmetric matrix with a positive diagonal metric is
real symmetric by the ratio test. This excludes $\QD$ for the
other seed. The two positions are $\wcode{112O|3}$ and
$\wcode{312O|3}$, in defective and diagonalizable order.

\paragraph{Choosing real parity outside the adjoint class.}
For the size-six seed $\wmat{010O|-}$ and the size-eight seeds
$W_{\mathrm d},W_{\mathrm q}$, let $\Theta$ be the commuting
antiunitary with $\Theta^2=-I$. We specify a real-parity basis
which retains a real orthogonal antiunitary coefficient.
The first seed has
$\chi(1+x)=x^6+7x^4+13x^2+1$, so it has no real eigenvalues.
Pair chains $x,\Theta x$ at conjugate eigenvalues and define
the antilinear involution $C$ by exchanging corresponding vectors.
For the real eigenvalues of $W_\alpha$, choose paired chains and
set $Cx=x$, $C\Theta x=-\Theta x$ on corresponding vectors.
Such chains exist directly here. At a semisimple eigenvalue use
a vector and its $\Theta$-image. For $W_{\mathrm d}$ use the last
coordinate pair as the tops of the two length-four chains.

In either case $CA=AC$ and $C\Theta=-\Theta C$, so $C$ commutes
with $\mathrm i\Theta$. In $C=HJ$ the positive factor $H$ and
the antiunitary involution $J$ therefore commute with
$\mathrm i\Theta$ by polar uniqueness. On each $H$-eigenspace of
eigenvalue $r>1$ use orthonormal pairs $x,\mathrm i\Theta x$ and
transport the basis by $J$ to the reciprocal eigenspace. At $r=1$
the $J$-real subspace is invariant under $\mathrm i\Theta$.
In this basis $C$ has a real involutory coefficient and
$\mathrm i\Theta$ has a real orthogonal coefficient. Hence
$u=\cirdepth$. Membership in $\VT$ together with $\UA$ would
give $\mathcal J$ by composing the two unitary equivalences.
Thus $v=\varnothing$.

For $W_{\mathrm q}$ make one final real orthogonal change to
exclude $\QD$. Write the current matrix as $X+\mathrm iY$ with
$X,Y$ real. If $Y+Y^{\mathsf T}\ne0$, take a real unit vector
$w$ with $w^{\mathsf T}Yw\ne0$ as the first basis vector. The
diagonal is then nonreal. Otherwise diagonalize the symmetric
part of $X$ by a real orthogonal matrix. Since the matrix is
non-Hermitian, some $x_{ij}=-x_{ji}\ne0$, which precludes
$d_i x_{ij}=d_jx_{ji}$ with positive weights. These changes
preserve all the other tests. We obtain $\wcode{020O|-}$,
$\wcode{120O|-}$ and $\wcode{320O|-}$.

\paragraph{The two joint forms.}
For $A_\alpha$ in \eqref{eq:adjoint-antiunitary-Aq} and
\eqref{eq:adjoint-antiunitary-Ad}, write $O$ for the real
orthogonal adjoint involution and $\Theta$ for the commuting
antiunitary. We have $O\Theta=-\Theta O$ and the joint commutant
of $A_\alpha,A_\alpha^\dagger$ is scalar. In the construction
of \cref{lem:joint-unitary-PT-JO}, choose $C=VKV^{-1}$ so that
$V^\dagger OV=O$ and both $A_\alpha$ and the coefficient of
$\Theta$ are real in the $V$ basis. For $A_{\mathrm q}$ take
$V=R^{-1}$, using $ORO=R^{-1}$ and $RS=SR^*$.
For $A=A_{\mathrm d}$ let $E$ be the last two columns of $I_8$,
$N=J_4(0)$ and put
\[
 \begin{aligned}
 V_0&=[A^3E,\ A^2E,\ AE,\ E],&
 B&=N\otimes\mathrm i(Z_0+X_0),\\
 V&=V_0(I-B/2+3B^2/8-5B^3/16).
 \end{aligned}
\]
Indeed $AV_0=V_0(N\otimes I_2)$, and block multiplication gives
$V_0^\dagger OV_0=O(I+B)$, $B^\dagger O=OB$ and $B^4=0$.
The polynomial is $(I+B)^{-1/2}$ and commutes with
$N\otimes I_2$ and the paired antiunitary. Thus $V^\dagger OV=O$,
as required. In both cases $C$ commutes with $\Theta$ and its
coefficient $S$ satisfies $S^\dagger OS=O$.

Write $C=HJ$ as in the lemma. Then $\Theta$ commutes with $H,J$
and anticommutes with $OJ$. Use the lemma's $OJ$-real basis on
reciprocal pairs. On the unit eigenspace of $H$ multiply each
$J$-real negative eigenvector of $O$ by $\mathrm i$. This makes
the entire basis $OJ$-real. Now $OJ=K$, $J=OK$ and the real
parity is $\mathcal P=HO$, with $H$ diagonal and $O$ a signed
permutation. The coefficient $X$ of $\mathrm i\Theta$ is real
orthogonal and skew-symmetric. It preserves the $H$-eigenspaces
and anticommutes with $O$. Consequently $XO$ is a real symmetric
orthogonal transpose witness. This gives $j=3$, $u=\cirdepth$
and $v=\bothdepth$, since complex symmetry would force $\US$.

For the diagonalizable joint form suppose a positive diagonal
metric $D$ exists. Average it with $\mathcal P^{\mathsf T}D\mathcal P$,
also a positive diagonal metric by the real parity equation.
Then $\mathcal P^{\mathsf T}D\mathcal P=D$. On a reciprocal
pair $D=\diag(d,dr^2)$, so $OD=dr\mathcal P$. On each remaining
line $OD=d\mathcal P$. The product $OD$ commutes with the matrix
because both factors are adjoint metrics and $O^2=I$.
Its square is positive diagonal and hence commutes with the
adjoint too. The scalar joint commutant forces this square to be
scalar. All the positive factors above must coincide, so
$OD$ is a scalar multiple of $\mathcal P$. Commutation with
$\mathcal P$ and the parity equation would make the matrix real,
contrary to exclusion from $\US$. The joint forms therefore have
codes $\wcode{123O|B}$ and $\wcode{323O|B}$.

\paragraph{The phase twist.}
Under the preceding diagonal unitary change $D$ on one reciprocal
pair, the new coefficients are $D^\dagger XD^*$ and
$D^\dagger(XO)D^*$. The two-by-two restriction of $X$ to that
pair vanishes by skew symmetry and preservation of the distinct
$H$-eigenspaces. The same is true of $XO$. Both invertible
matrices have nonzero links from the pair to its complement and
nonzero entries entirely in the complement, since otherwise their
rank would be at most four. Thus the twist leaves some real entries
and gives others a nonreal phase. No scalar restores reality.
Each matched space is a line by the scalar joint commutant, so
$\UO$ and $\VO$ are now absent. Symmetry of the transpose
coefficient persists, as does exclusion of $\QD$ under diagonal
unitary similarity. Together with the adjoint calculation this gives
$\wcode{1211|S}$ and $\wcode{3211|S}$.

\paragraph{Reproducible checks.}
The program
\texttt{anc/\allowbreak full\_code\_witnesses.py} checks the explicit rows by exact
arithmetic and records the cases established analytically above.
\texttt{anc/\allowbreak local21/local\_codes.py} checks the local examples, including
the prescribed polar choices. The lists overlap.
Running \texttt{anc/\allowbreak general\_signed\_catalogue.py} with
\texttt{--check-table} checks the selections, witnesses and
minimum sizes against \texttt{anc/\allowbreak full\_21\_catalogue.csv}.

\subsection{Index of the size-six and size-eight constructions}
\label{sec:general-signed-ledger}
Read the first column as a selection of exact values in the
five slots, as in \eqref{eq:code21-selection}. Each minimum is
taken over the codes satisfying the entire selection, by
\cref{cor:catalogue-projection-rule}. For example, the selection
in \eqref{eq:code21-selection} is attained by $\wmat{323O|B}$
at eight. It also admits $\wcode{323O|O}$, which first occurs
at ten. The last column identifies one matrix attaining each
minimum. The proofs are in
\cref{sec:general-signed-seeds,sec:sharp-minimum-dimensions}.
\begingroup\small
\setlength{\tabcolsep}{5pt}\renewcommand{\arraystretch}{1.1}
\begin{longtable}{@{}ccl@{}}
\caption{Five-coordinate selections with sharp minima at six and eight.}
\label{tab:general-signed-ledger}\\
\toprule Selection & Minimum size $d$ & Witness\\\midrule\endfirsthead
\toprule Selection & Minimum size $d$ & Witness\\\midrule\endhead
\bottomrule\endfoot
\selectcode{0}{0}{0}{[1O]}{N} & $6$ & $\wmat{0001|-}$\\
\selectcode{0}{1}{0}{[1O]}{N} & $6$ & $\wmat{010O|-}$\\
\selectcode{0}{2}{0}{[1O]}{N} & $6$ & $\wmat{020O|-}$\\
\selectcode{[12]}{0}{0}{[1O]}{N} & $8$ & $\wmat[\mathrm c]{1001|-}$\\
\selectcode{[12]}{0}{1}{[1O]}{N} & $8$ & $\wmat[\mathrm c]{1011|S}$\\
\selectcode{[12]}{0}{[23]}{[1O]}{N} & $8$ & $\wmat[\mathrm c]{1031|S}$\\
\selectcode{[12]}{1}{0}{0}{N} & $6$ & $\wmat{2100|-}$\\
\selectcode{[12]}{1}{0}{[1O]}{N} & $8$ & $\wmat[\mathrm c]{110O|-}$\\
\selectcode{[12]}{1}{0}{[SB]}{N} & $6$ & $\wmat[\mathrm c]{210B|-}$\\
\selectcode{[12]}{1}{1}{0}{N} & $6$ & $\wmat[\mathrm c]{2110|-}$\\
\selectcode{[12]}{1}{1}{[1O]}{N} & $8$ & $\wmat[\mathrm c]{111O|S}$\\
\selectcode{[12]}{1}{1}{[SB]}{N} & $6$ & $\wmat[\mathrm c]{211B|S}$\\
\selectcode{[12]}{1}{[23]}{0}{N} & $6$ & $\wmat{2130|-}$\\
\selectcode{[12]}{1}{[23]}{[1O]}{N} & $8$ & $\wmat{113O|B}$\\
\selectcode{[12]}{1}{[23]}{[1O]}{3} & $8$ & $\wmat{112O|3}$\\
\selectcode{[12]}{1}{[23]}{[SB]}{N} & $6$ & $\wmat{213B|B}$\\
\selectcode{[12]}{2}{0}{[1O]}{N} & $8$ & $\wmat[\mathrm c]{120O|-}$\\
\selectcode{[12]}{2}{1}{[1O]}{N} & $8$ & $\wmat[\mathrm c]{1211|S}$\\
\selectcode{[12]}{2}{[23]}{[1O]}{N} & $8$ & $\wmat{123O|B}$\\
\selectcode{[34]}{0}{0}{[1O]}{N} & $8$ & $\wmat[\mathrm c]{3001|-}$\\
\selectcode{[34]}{0}{1}{[1O]}{N} & $8$ & $\wmat[\mathrm c]{3011|S}$\\
\selectcode{[34]}{0}{[23]}{[1O]}{N} & $8$ & $\wmat[\mathrm c]{3031|S}$\\
\selectcode{[34]}{1}{0}{0}{N} & $6$ & $\wmat{3100|-}$\\
\selectcode{[34]}{1}{0}{[1O]}{N} & $8$ & $\wmat[\mathrm c]{310O|-}$\\
\selectcode{[34]}{1}{0}{[SB]}{N} & $6$ & $\wmat[\mathrm c]{310B|-}$\\
\selectcode{[34]}{1}{1}{0}{N} & $6$ & $\wmat[\mathrm c]{3110|-}$\\
\selectcode{[34]}{1}{1}{[1O]}{N} & $8$ & $\wmat[\mathrm c]{311O|S}$\\
\selectcode{[34]}{1}{1}{[SB]}{N} & $6$ & $\wmat[\mathrm c]{311B|S}$\\
\selectcode{[34]}{1}{[23]}{0}{N} & $6$ & $\wmat{3130|-}$\\
\selectcode{[34]}{1}{[23]}{[1O]}{N} & $8$ & $\wmat{313O|B}$\\
\selectcode{[34]}{1}{[23]}{[1O]}{3} & $8$ & $\wmat{312O|3}$\\
\selectcode{[34]}{1}{[23]}{[SB]}{N} & $6$ & $\wmat{313B|B}$\\
\selectcode{[34]}{2}{0}{[1O]}{N} & $8$ & $\wmat[\mathrm c]{320O|-}$\\
\selectcode{[34]}{2}{1}{[1O]}{N} & $8$ & $\wmat[\mathrm c]{3211|S}$\\
\selectcode{[34]}{2}{[23]}{[1O]}{N} & $8$ & $\wmat{323O|B}$\\
\selectcode{5}{1}{[23]}{[SB]}{N} & $8$ & $\wmat{513B|B}$\\
\end{longtable}\endgroup
\FloatBarrier

\section{Dimension key and Euler regions}
\label{sec:Euler-projections}
Each diagram retains a few classes and leaves the others unrestricted.
For example, $(\RR\cap\EE)\setminus\PP$ first occurs at size six.
Requiring $\HH$ in the same region changes the minimum to eight.
The dimension key summarizes such changes, and
\cref{sec:Euler-realizability-ledger} links the regions to the
corresponding witnesses or exclusion proofs.

\paragraph{Checking the figures.}
The program \texttt{anc/\allowbreak euler\_region\_checks.py}
reads all $587$ exact codes from \texttt{anc/\allowbreak full\_21\_catalogue.csv}.
It applies \cref{cor:catalogue-projection-rule} in the ambient set of
each panel through size sixteen. It checks the minima in
\cref{tab:diamond-minima,tab:junction-four-witnesses,tab:junction-H-witnesses,tab:H-neighbour-patterns,tab:eu-full}
and the panel counts in \cref{sec:Euler-V-ledger}. It also checks
the minimum-size labels against the full codes, samples the planar
contours and tests witness positions and membership labels.
For the two top views in
\cref{fig:Euler-junction-union,fig:Euler-junction-H-common} it
checks the spatial model. Sampling can reveal a drawing error.
The proofs and exact witnesses establish the mathematical claims.
The programs \texttt{anc/\allowbreak diamond\_checks.py} and
\texttt{anc/\allowbreak junction\_checks.py} check the
additional matrices and witness restrictions by exact arithmetic.
The three intersection checks compare the printed minima with
the witness labels and verify the algebraic certificates for the
constructions. The arguments excluding smaller sizes are
given in the text.

The program \texttt{anc/\allowbreak full\_intersection\_bounds.py} recomputes the
successive bounds in \cref{tab:refined-full-bounds} and checks the
size-two witnesses against the membership tests. Its size-three
counterpart, \texttt{anc/\allowbreak size\_three\_catalogue.py}, reclassifies
all $110$ representatives and checks the three exclusions against
the candidate list. The program \texttt{anc/\allowbreak size\_four\_catalogue.py}
checks all $192$ decisions, compares the $174$ interior positions
with the printed table and checks the additional size-five count.
The program \texttt{anc/\allowbreak size\_six\_catalogue.py} checks the $251$
decisions at six and seven and the constructions at eight for the
nine excluded positions. The program \texttt{anc/\allowbreak size\_eight\_catalogue.py}
checks the $466$ decisions at eight and nine and the later
constructions in \cref{thm:late-thirteen}. The necessity proofs are in
\cref{sec:full-three-classification,sec:full-four-classification,sec:full-six-classification,sec:full-eight-classification,sec:delayed-thirteen}.
The program \texttt{anc/\allowbreak full\_21\_closure.py} checks the final catalogue
and the positive-intersection counts in \cref{sec:full-stable,sec:positive-full}.
The program \texttt{anc/\allowbreak final\_minima.py} verifies the last $119$
interior representatives in \cref{thm:final-minima}.
From the directory containing the main source, run the checks with
\begin{verbatim}
python anc/run_checks.py
\end{verbatim}
The file \texttt{anc/README.md} lists the dependencies,
the scope of each check and the commands for the witness files in
\cref{sec:five-slot-verification}.

\subsection{Dimension key}
In \cref{fig:Euler-diamonds} both parents have one internal region
at size one and three at size two. The antiunitary parent has five
from size four, the transpose parent from size eight. Within the transpose
overlap, the first failure of a common witness occurs at four
by \cref{prop:diamond-common-witness}. \Cref{tab:junction-map}
records the first strict size for each of the eleven junctions.
The two-coordinate table \cref{tab:eu-full} stabilizes at four,
and \cref{tab:H-neighbour-patterns} at eight. The key below groups
the dimension-dependent relations used in the diagrams.
\begin{table}[htbp]
\centering\small
\begin{tabularx}{\linewidth}{@{}lX@{}}
\toprule Scope & Relations that control the diagrams\\\midrule
Every $n$ & $\HH\cup\PTO\subseteq\US\subseteq\UA\subseteq\GG$,
$\HH\subseteq\QD\cap\JS\cap\US\cap\VS$,
$\RSym=\HH\cap\CSym\subseteq\HH\cap\PTO$,
$\HH\cap\PP=\HH\cap\PTO$ and
$\CSym\cap\US=\CSym\cap\PTO$. The witnesses for different
memberships may be chosen separately.\\
$n=1$ & All four transpose classes equal $\C$. The remaining seventeen classes equal $\R$.\\
$n=2$ & $\UA=\US=\mathcal J=\GG=\CC$, $\QQ\subseteq\PP$,
$\HH\subseteq\PTO$ and $\RR\cap\JO\subseteq\PP$.\\
$n=3$ & $\JS\subsetneq\JO\subsetneq\mathcal J\subsetneq\UA=\US\subsetneq\GG=\CC$.\\
$n\geq3$ & Each of $\UA,\US$ is incomparable with each of $\QQ,\RR,\EE,\PP$.
Also $\HH\nsubseteq\PP$ and $\mathcal J\subsetneq\GG$.\\
$n\leq3$ & $\UA=\US$, hence $\PP\cap\UA=\PP\cap\US$.\\
$n\geq4$ & Each of $\UA,\US$ is incomparable with each of $\mathcal J,\JO,\JS$.
We have $\GG\subsetneq\CC$, $\US\subsetneq\UA$ and
$\CSym\cap\PTO\subsetneq\CSym\cap\mathcal J$.
The witness $\wmat[\mathrm c]{022O|B}$ separates
$\PP\cap\US$ from $\PP\cap\UA$.\\
$n\leq5$ & $\UA\setminus\US\subseteq\mathcal J$,
$\EE\cap\RR=\PP\cap\RR$ and $\EE\cap\QQ=\PP\cap\QQ$.\\
$n\geq6$ & $\wmat{010O|-}$ witnesses $\UA\setminus(\US\cup\mathcal J)$.
Both $(\EE\cap\QQ\cap\JS)\setminus\PP$ and
$((\RR\setminus\QQ)\cap\EE\cap\JS)\setminus\PP$ are nonempty.\\
$n\leq7$ & $\VT=\VS$, $\EE\cap\HH=\PTO\cap\HH$ and
$\RR\cap\UA=\RR\cap\US$.\\
$n\geq8$ & $\VS\subsetneq\VT$ and $(\EE\cap\HH)\setminus\PTO\ne\varnothing$.
Both $(\QQ\cap\UA)\setminus\US$ and
$((\RR\setminus\QQ)\cap\UA)\setminus\US$ meet $\JS$,
hence also $\JO$ and $\mathcal J$.\\
$n\geq10$ & All $28$ attainable $(u,v)$ pairs occur inside $\GG$,
including the four with $u,v\in\{1,\cirdepth\}$.\\
\bottomrule
\end{tabularx}
\caption{Dimension key for the Euler diagrams of the twenty-one classes.
Proofs and separating examples are given in
\cref{thm:hierarchy-complete,prop:ER-shared-six-sharp,thm:ER-H-seven-collapse,thm:adjoint-antiunitary-eight,thm:gi-uv-full}.}
\label{tab:hierarchy-dimension-key}
\end{table}
The first three transpose comparisons
\cref{fig:Euler-R-V,fig:Euler-E-V,fig:Euler-J-V} use $\GG$ as
the frame. The two parts of the last comparison in
\cref{fig:Euler-U-V,fig:Euler-U-V-exterior} partition $\GG$
according to membership in $\UA\cap\VT$. For positions outside
$\GG$ see \cref{tab:gi-coverage,tab:gi-ambient}.
The five-class calculation in \cref{sec:five-class-reductions}
gives $1,9,17$ distinct intersections at sizes $1,2,\geq3$.
For all twenty-one classes the corresponding count stabilizes
at $586$ from size eight by \cref{thm:positive-586}.
For the real dimensions of the individual classes see \cref{sec:parameters}.

\subsection{Signed Euler regions and their dimension thresholds}
\label{sec:Euler-realizability-ledger}
An intersection requires positive membership. A \emph{signed region}
also specifies nonmembership, such as
$(\PP\setminus\PTO)\cap(\GG\setminus\mathcal J)$.
\Cref{tab:diamond-minima,tab:junction-map,tab:junction-four-witnesses,tab:H-neighbour-patterns,tab:gi-ambient,tab:gi-coverage}
give the thresholds and proof locations for the full tests.
To recover the local regions below, use
\cref{cor:catalogue-projection-rule} with the indicated ambient set.
For the junction at $\GG$, \cref{thm:junction-sixteen} certifies all
twelve labelled regions in panel (a) of \cref{fig:Euler-junction-union}
and all sixteen spatial regions underlying panel (b). Witnesses and
sharp thresholds are in \cref{tab:junction-four-witnesses}; overlapping
discs in the top view do not define separate planar membership cells.
Each table below uses the tests specified for its Euler diagram.
They are projections of \eqref{eq:gi-five-branches}. For example,
a column headed $\JO$ includes $\JS$, and a column headed $\US$
includes the overlap with $\UO$.
For a finer region, impose the extra tests on the exact codes
before taking the minimum. The ten tables indexed by
\cref{tab:gi-coverage} give all two-coordinate refinements in $\GG$.

The symbol \textbf{W} denotes a witnessed region. An entry $A[d]$
gives a matrix of size $d$ and proves nonemptiness for every
$n\geq d$ by \cref{sec:witness-extension-rule}. The symbol
\textbf{I} denotes impossibility in the indicated range.
For additional small witnesses see
\hyperref[sec:additional-local-witnesses]{the two- and three-dimensional constructions}.
The projection tables below start at $n\geq2$ unless stated
otherwise. At $n=1$ the only pattern for the four tests at $\GG$ is
$\pcode{1111|.}$, since the four classes coincide with the real
scalars. Its exact code is $\wcode{633B|3}$.

\subsubsection{Index of witnesses by exact code}
\label{sec:witness-reverse-index}
This index links the witnesses named in the proofs and diagrams
to their definitions. Each formula uses the local notation of the
cited construction. Several matrices may share an exact code.
A numerical index distinguishes examples, and $\mathrm c$ marks
the representative chosen in a witness table. To locate a
$\mathrm c$ entry, look up its exact code in
\cref{sec:signed-two-certificates,tab:small-catalogue-three-witnesses,tab:four-signed-witnesses,tab:general-signed-ledger}
for sizes two, three, four and six or eight, respectively.
The index below includes the $\mathrm c$ example used in the
antiunitary ledger. The other table representatives are indexed at
their definitions. For the sixteen matrices $B_i$ certifying
the inclusion order and their sublists at each size, see
\cref{tab:optimal-separators,tab:optimal-sublists}. The
\hyperref[sec:auxiliary-examples]{six auxiliary examples} supply
other exact positions used in the intersection proofs.

Each size here belongs to the displayed construction. The first
size of its exact code or of a larger region may be smaller.
For the complete lists through size nine see
\cref{thm:full-two-43,tab:three-full-codes,tab:four-full-codes,cor:full-five-187,tab:six-full-codes,tab:eight-full-codes}
and their witness files. For all sizes use
\cref{thm:late-thirteen,thm:final-minima,cor:full-all-sizes}
and \texttt{anc/\allowbreak full\_21\_catalogue.csv}.
\begingroup\small
\setlength{\tabcolsep}{4pt}
\begin{longtable}{@{}lcp{4.0cm}p{6.3cm}@{}}
\caption{Witnesses indexed by exact code. Each size refers to the displayed
construction and may exceed the minimum for that code.}
\label{tab:witness-code-index}\\
\toprule Primary identifier & Size & Matrix or construction & Definition / certificate\\\midrule
\endfirsthead
\toprule Primary identifier & Size & Matrix or construction & Definition / certificate\\\midrule
\endhead
\bottomrule\endfoot
$\wmat{0000|-}$ & $3$ & Scaled similarity by $V$ & \cref{eq:junction-four-exterior}\\
$\wmat{0000|1}$ & $8$ & $NA_+N^\dagger$ & \cref{eq:gi-ev-eight}\\
$\wmat{0000|O}$ & $8$ & $MA_+M^\dagger$ & \cref{eq:gi-ev-eight}\\
$\wmat{0001|-}$ & $6$ & Phase change by $D$ & \cref{sec:six-antiunitary-variants}\\
$\wmat{000S|-}$ & $3$ & Phase change by $U$ & \cref{eq:junction-singleton-U}\\
$\wmat{0010|-}$ & $4$ & $\Phi_4 B\Phi_4^\dagger$ & \cref{eq:gi-jv-four}\\
$\wmat{0011|B}$ & $4$ & $\Phi_4L_4\Phi_4^\dagger$ & \cref{eq:diamond-U-parent}\\
$\wmat{0011|O}$ & $10$ & $A_{LD}$ & \cref{eq:gi-uv-four}\\
$\wmat{001S|O}$ & $8$ & $D_1L_8D_1^\dagger$ & \cref{eq:gi-jv-twists}\\
$\wmat{002S|1}$ & $8$ & $D_2L_8D_2^\dagger$ & \cref{eq:gi-jv-twists}\\
$\wmat{002S|S}$ & $4$ & Separated sum & \cref{eq:gi-ej-four}\\
$\wmat{0030|-}$ & $4$ & Metric $\diag(I_2,-I_2)$ & \cref{eq:junction-singleton-J}\\
$\wmat{0031|1}$ & $10$ & $A_\Phi$ & \cref{eq:gi-uv-four}\\
$\wmat{0031|S}$ & $4$ & $EAE^\dagger$ & \cref{eq:gi-ju-four}\\
$\wmat{003S|1}$ & $8$ & $D_3L_8D_3^\dagger$ & \cref{eq:gi-jv-twists}\\
$\wmat[2]{003S|S}$ & $2$ & $X_0+\mathrm iY$ & \cref{eq:ER-JO-exclusion}\\
$\wmat{003S|S}$ & $2$ & $B_7$ & \cref{eq:UA-two-without-real}\\
$\wmat{0100|-}$ & $3$ & Similarity by $R_3$ & \cref{eq:ledger-three-witnesses}\\
$\wmat{0100|1}$ & $8$ & $LA_-L^\dagger$ & \cref{eq:gi-ev-eight}\\
$\wmat{0100|O}$ & $8$ & $A_-$ & \cref{eq:gi-ev-eight}\\
$\wmat{010B|-}$ & $5$ & Separated sum & \cref{prop:gi-uv-split}\\
$\wmat{010O|-}$ & $6$ & Block form, $S=I_3\otimes J_0$ & \cref{eq:general-K6}\\
$\wmat{0111|S}$ & $4$ & $C_+$ & \cref{eq:eu-twists}\\
$\wmat{011B|1}$ & $10$ & Separated sum & \cref{prop:gi-uv-split}\\
$\wmat{011B|S}$ & $4$ & Separated sum & \cref{prop:gi-uv-split}\\
$\wmat{011O|1}$ & $10$ & $A_L$ & \cref{eq:gi-uv-four}\\
$\wmat{011O|S}$ & $4$ & $DAD^\dagger$ & \cref{eq:gi-ju-four}\\
$\wmat{011S|S}$ & $2$ & Real shear & \cref{eq:ledger-two-witnesses}\\
$\wmat{0120|-}$ & $4$ & $QAQ^\dagger$ & \cref{eq:gi-jv-four}\\
$\wmat{0121|S}$ & $4$ & $EBE^\dagger$ & \cref{eq:gi-ju-four}\\
$\wmat{012B|B}$ & $4$ & Separated sum & \cref{sec:gi-uv-full}\\
$\wmat{012B|O}$ & $10$ & Separated sum & \cref{prop:gi-uv-split}\\
$\wmat{012O|3}$ & $4$ & Symmetric $X+\mathrm iY$ & \cref{eq:intersection-four-obstruction}\\
$\wmat{012S|S}$ & $4$ & Separated sum & \cref{eq:gi-ej-four}\\
$\wmat{013B|B}$ & $2$ & $B_4=J_0+\mathrm iD$ & \cref{eq:JO-included-nonreal}\\
$\wmat{013O|B}$ & $4$ & $B_{14}=L_4$ & \cref{eq:UA-minus-without-plus}\\
$\wmat{013O|O}$ & $10$ & $A_I$ & \cref{eq:gi-uv-four}\\
$\wmat{013S|S}$ & $2$ & $A_{t=2}$ & \cref{ex:fullcode-At}\\
$\wmat{0200|-}$ & $3$ & Oblique parity & \cref{eq:junction-singleton-E}\\
$\wmat{0200|1}$ & $8$ & $LA_+L^\dagger$ & \cref{eq:gi-ev-eight}\\
$\wmat{0200|O}$ & $8$ & $A_+$ & \cref{eq:gi-ev-eight}\\
$\wmat{020O|-}$ & $6$ & Real parity basis & \cref{sec:six-antiunitary-variants}\\
$\wmat{0211|S}$ & $4$ & $C_-$ & \cref{eq:eu-twists}\\
$\wmat{021S|S}$ & $2$ & $\widetilde G(6)$ & \cref{eq:ledger-two-witnesses}\\
$\wmat[\mathrm c]{022O|B}$ & $4$ & $W_{13}$ & \cref{tab:four-signed-witnesses}, row 13\\
$\wmat{0230|-}$ & $4$ & $V(R_1+\mathrm iY_0)V^{-1}$ & \cref{eq:junction-minimal-M4}\\
$\wmat{023B|B}$ & $4$ & $A_0$ & \cref{eq:eu-pair}\\
$\wmat{023O|B}$ & $4$ & $A_-$ & \cref{eq:eu-pair}\\
$\wmat{023S|S}$ & $2$ & Oblique parity, $A^2=-I$ & \cref{prop:gi-re-full}\\
$\wmat{030B|-}$ & $3$ & Real triangle & \cref{eq:junction-singleton-U}\\
$\wmat{031B|1}$ & $8$ & $\Phi_8L_8\Phi_8^\dagger$ & \cref{eq:diamond-V-parent}\\
$\wmat{031B|S}$ & $2$ & $G(6)$ & \cref{eq:intersections-two-families}\\
$\wmat{032B|B}$ & $2$ & $B_8=L(1)$ & \cref{prop:gi-rj-full}\\
$\wmat{032B|O}$ & $8$ & $B_{16}=L_8$ & \cref{prop:skew-union-thresholds}\\
$\wmat{033B|3}$ & $2$ & $\mathrm iF$ & \cref{prop:hierarchy-real-symmetric-gap}\\
$\wmat{033B|B}$ & $2$ & $F(-1)$ & \cref{eq:intersections-two-families}\\
$\wmat{033B|O}$ & $8$ & Phase change of $L_8$ & \cref{eq:H-neighbour-phases}\\
$\wmat[2]{1000|-}$ & $3$ & Defective $\widetilde W_0$ & \cref{thm:gi-ru-full}\\
$\wmat{1001|-}$ & $8$ & $L(T_0+I_8)L^\dagger$ & \cref{thm:gi-ru-full}\\
$\wmat{100S|-}$ & $3$ & Scaled weighted shift & \cref{eq:junction-minimal-Z3}\\
$\wmat{101S|B}$ & $2$ & $I_2+(1+\mathrm i)N_2$ & \cref{prop:gi-re-full}\\
$\wmat{110B|-}$ & $6$ & $I_6+A_{6,\mathrm d}$ & \cref{prop:gi-re-full}\\
$\wmat{112O|3}$ & $8$ & $C_{8,\mathrm d}$ & \cref{sec:general-signed-seeds}\\
$\wmat{113B|B}$ & $6$ & $B_{6,\mathrm d}+I_6$ & \cref{sec:full-six-classification}, \eqref{eq:ER-shared-six-witnesses}\\
$\wmat{113O|B}$ & $8$ & $A_{\mathrm d}$ & \cref{eq:adjoint-antiunitary-Ad}\\
$\wmat{120O|-}$ & $8$ & $T_0+I_8$ & \cref{thm:gi-ru-full}\\
$\wmat{121O|S}$ & $8$ & $T(0)$ & \cref{prop:real-spectrum-unitary-square-gap}\\
$\wmat{123B|B}$ & $4$ & Separate witnesses & \cref{prop:gi-rub}\\
$\wmat{123O|B}$ & $8$ & $T_{8,\mathrm d}$ & \cref{sec:general-signed-seeds}\\
$\wmat{123S|S}$ & $2$ & $I_2+\begin{psmallmatrix}3\mathrm i&9\\1&-3\mathrm i\end{psmallmatrix}$ & \cref{prop:gi-re-full}\\
$\wmat[2]{130B|-}$ & $3$ & $T(1/\sqrt3)$ & \cref{eq:intersections-real-triangle}\\
$\wmat{130B|-}$ & $3$ & $B_{11}=E_{12}+2E_{23}$ & \cref{eq:junction-minimal-Z3}\\
$\wmat{131B|1}$ & $8$ & Symplectic shear & \cref{thm:gi-rv-full}\\
$\wmat{131B|S}$ & $2$ & $I_2+G(5)$ & \cref{prop:gi-rj-full}\\
$\wmat{132B|B}$ & $2$ & $I_2+L(0)$ & \cref{prop:gi-rj-full}\\
$\wmat{132B|O}$ & $8$ & Symplectic shear & \cref{thm:gi-rv-full}\\
$\wmat{133B|3}$ & $2$ & $I_2+F+\mathrm i Z$ & \cref{thm:gi-rv-full}\\
$\wmat{133B|B}$ & $2$ & $B_2=I_2+N_2$ & \cref{tab:optimal-separators}\\
$\wmat{2000|-}$ & $3$ & Defective $\widetilde W_1$ & \cref{thm:gi-ru-full}\\
$\wmat{2001|-}$ & $8$ & $LT_0L^\dagger$ & \cref{thm:gi-ru-full}\\
$\wmat{201S|B}$ & $2$ & $B_3=(1+\mathrm i)N_2$ & \cref{tab:optimal-separators}\\
$\wmat{2100|-}$ & $6$ & $R_{6,\mathrm d}$ & \cref{sec:general-signed-seeds}\\
$\wmat{210B|-}$ & $6$ & $A_{6,\mathrm d}$ & \cref{eq:ER-six-defective-witness}\\
$\wmat{2130|-}$ & $6$ & $P_{6,\mathrm d}$ & \cref{sec:general-signed-seeds}\\
$\wmat{213B|B}$ & $6$ & $B_{6,\mathrm d}$ & \cref{eq:ER-shared-six-witnesses}\\
$\wmat{220O|-}$ & $8$ & $T_0$ & \cref{thm:gi-ru-full}\\
$\wmat{221S|S}$ & $2$ & $\widetilde G(5)$ & \cref{eq:ledger-two-witnesses}\\
$\wmat{2230|-}$ & $4$ & $B_{15}=N$ & \cref{eq:optimal-N,sec:full-four-classification}\\
$\wmat{223B|B}$ & $4$ & Separate witnesses & \cref{prop:gi-rub}\\
$\wmat{223S|S}$ & $2$ & Oblique parity, $A^2=0$ & \cref{prop:gi-re-full}\\
$\wmat{230B|-}$ & $3$ & Double block at zero & \cref{thm:gi-rv-full}\\
$\wmat{231B|1}$ & $8$ & Symplectic shear & \cref{thm:gi-rv-full}\\
$\wmat{231B|S}$ & $2$ & $G(5)$ & \cref{eq:intersections-two-families}\\
$\wmat{232B|B}$ & $2$ & $L(0)$ & \cref{prop:gi-rj-full}\\
$\wmat{232B|O}$ & $8$ & Symplectic shear & \cref{thm:gi-rv-full}\\
$\wmat{233B|3}$ & $2$ & $F+\mathrm i Z$ & \cref{thm:gi-rv-full}\\
$\wmat{233B|B}$ & $2$ & $F(0)$ & \cref{eq:intersections-two-families}\\
$\wmat[2]{233B|B}$ & $4$ & Separate witnesses & \cref{eq:diamond-V-separate}\\
$\wmat{3000|3}$ & $3$ & Symmetric, trace zero & \cref{eq:symmetric-Q-outside-PT-three}\\
$\wmat{3000|S}$ & $3$ & Upper triangular & \cref{eq:junction-singleton-R}\\
$\wmat{3001|-}$ & $8$ & $LT_3L^\dagger$ & \cref{thm:gi-ru-full}\\
$\wmat{3030|-}$ & $4$ & $D+\mathrm iG_4/10$ & \cref{eq:UA-J-separation-four}\\
$\wmat{3100|-}$ & $6$ & $R_{6,\mathrm q}$ & \cref{sec:general-signed-seeds}\\
$\wmat{310B|-}$ & $6$ & $A_{6,\mathrm q}$ & \cref{eq:ER-six-Q-witness}\\
$\wmat{312O|3}$ & $8$ & $C_{8,\mathrm q}$ & \cref{sec:general-signed-seeds}\\
$\wmat{3130|-}$ & $6$ & $P_{6,\mathrm q}$ & \cref{sec:general-signed-seeds}\\
$\wmat{313B|B}$ & $6$ & $B_{6,\mathrm q}$ & \cref{eq:ER-shared-six-witnesses}\\
$\wmat{313O|B}$ & $8$ & $A_{\mathrm q}$ & \cref{eq:adjoint-antiunitary-Aq}\\
$\wmat[2]{3200|-}$ & $3$ & Similarity by $R_3 V_3$ & \cref{eq:ledger-three-witnesses}\\
$\wmat{3200|S}$ & $3$ & Three-level PT example & \cref{eq:UA-PT-separation-three}\\
$\wmat{320O|-}$ & $8$ & $T(1)$ & \cref{prop:real-spectrum-unitary-square-gap}\\
$\wmat[2]{320O|-}$ & $8$ & $T_3$ & \cref{thm:gi-ru-full}\\
$\wmat{321S|B}$ & $2$ & Oblique parity & \cref{eq:gi-ev-two}\\
$\wmat[2]{321S|S}$ & $2$ & $\widetilde G(3)$ & \cref{eq:ledger-two-witnesses}\\
$\wmat{321S|S}$ & $2$ & Triangular idempotent & \cref{eq:UA-oblique-two}\\
$\wmat{322S|S}$ & $4$ & Separated sum & \cref{eq:gi-ej-four}\\
$\wmat{3230|-}$ & $4$ & $V(R_0+\mathrm iY_0)V^{-1}$ & \cref{eq:junction-signed-W4}\\
$\wmat{323B|B}$ & $4$ & Separate witnesses & \cref{prop:gi-rub}\\
$\wmat{323O|B}$ & $8$ & $T_{8,\mathrm q}$ & \cref{sec:general-signed-seeds}\\
$\wmat{323S|S}$ & $2$ & Oblique parity, $A^2=2I$ & \cref{eq:PT-versus-orthogonal-witness}\\
$\wmat{330B|-}$ & $3$ & $T(1/4)$ & \cref{eq:intersections-real-triangle}\\
$\wmat{331B|1}$ & $8$ & Symplectic shear & \cref{thm:gi-rv-full}\\
$\wmat{331B|S}$ & $2$ & $B_9=G(3)$ & \cref{eq:intersections-two-families}\\
$\wmat{332B|B}$ & $2$ & $RL(-1)R^{\mathsf T}$ & \cref{prop:gi-rj-full}\\
$\wmat{332B|O}$ & $8$ & Symplectic shear & \cref{thm:gi-rv-full}\\
$\wmat{333B|3}$ & $2$ & $2F+\mathrm i Z$ & \cref{thm:gi-rv-full}\\
$\wmat{333B|B}$ & $2$ & Upper triangular & \hyperref[ex:aux-triangular]{Triangular example}\\
$\wmat[2]{333B|B}$ & $3$ & Rank-one idempotent & \cref{eq:intersections-idempotent}\\
$\wmat{4000|-}$ & $3$ & $T$ & \cref{eq:hierarchy-diagonal-triangle}\\
$\wmat{4011|S}$ & $8$ & Diagonal phase change & \cref{thm:gi-ru-full}\\
$\wmat{410B|-}$ & $8$ & $D^{-1}HD$ & \cref{eq:gi-re-diagonal}\\
$\wmat{411S|O}$ & $8$ & Diagonal metric & \cref{tab:eight-qd-projection}\\
$\wmat{4130|-}$ & $10$ & Two extra lines & \cref{thm:late-thirteen}\\
$\wmat{4131|S}$ & $12$ & Skew conjugation & \cref{thm:late-thirteen}\\
$\wmat{413S|1}$ & $12$ & Skew transpose & \cref{thm:late-thirteen}\\
$\wmat{413S|S}$ & $9$ & Exceptional plane & \cref{lem:eight-jo}\\
$\wmat{4200|-}$ & $3$ & $B_{12}=F$ & \cref{eq:optimal-F,sec:full-three-classification}\\
$\wmat{4200|B}$ & $3$ & Reversal witness & \cref{eq:H-neighbour-three}\\
$\wmat{420B|-}$ & $6$ & Separate witnesses & \cref{prop:gi-rub}\\
$\wmat{4211|B}$ & $8$ & Diagonal metric & \cref{tab:eight-qd-projection}\\
$\wmat{421S|S}$ & $2$ & $B_6$ & \cref{tab:optimal-separators}\\
$\wmat{422S|S}$ & $4$ & Oblique parity & \cref{tab:four-full-codes}\\
$\wmat{4230|-}$ & $4$ & Diagonal similarity & \cref{eq:H-neighbour-four}\\
$\wmat{423B|B}$ & $6$ & $A_+$ & \cref{sec:full-six-classification}\\
$\wmat{423O|B}$ & $8$ & Diagonal similarity & \cref{eq:H-neighbour-eight}\\
$\wmat{423S|S}$ & $3$ & Oblique parity & \cref{tab:three-full-codes}\\
$\wmat{430B|-}$ & $3$ & Real tridiagonal & \cref{eq:H-neighbour-three}\\
$\wmat{431B|1}$ & $8$ & $\Phi_8 A\Phi_8^\dagger$ & \cref{cor:diamond-V-positive}\\
$\wmat{431B|S}$ & $2$ & Diagonal metric & \cref{cor:diamond-V-positive}\\
$\wmat{432B|B}$ & $2$ & $L_2$ & \hyperref[ex:aux-L2]{Orthogonal adjoint example}\\
$\wmat[2]{432B|B}$ & $2$ & $2\sigma_y+\mathrm i\sigma_x$ & \cref{tab:full-two-integers}\\
$\wmat{432B|O}$ & $8$ & Diagonal metric & \cref{eq:diamond-V-positive}\\
$\wmat{433B|B}$ & $2$ & $F(4)$ & \cref{eq:intersections-two-families}\\
$\wmat{433B|O}$ & $8$ & Phase change of $G$ & \cref{eq:H-neighbour-phases}\\
$\wmat[2]{503S|S}$ & $3$ & Couplings $\pm\mathrm i/10$ & \eqref{eq:UA-H-no-real}\\
$\wmat{503S|S}$ & $3$ & $B_{10}$, edges $\pm\mathrm i$ & \cref{eq:intersections-H-triangle}\\
$\wmat{513B|B}$ & $8$ & $X+\mathrm i\epsilon Y$ & \cref{ex:ER-H-eight}\\
$\wmat{533B|B}$ & $2$ & $B_5$, parity $Z$ & \cref{eq:junction-nonreal-Hermitian-witness}\\
$\wmat{633B|3}$ & $n$ & $D_n$ & \cref{eq:junction-common-diagonal}\\
\end{longtable}\endgroup
The small-dimensional tables identify their other representatives
by the exact code in each row. Row numbers locate rank certificates.
Parameterised families such as $F(t),G(t),T(e)$ and intermediate
matrices retain local names. A fixed instance receives an exact
identifier once all five slots have been determined.

\subsubsection{The main sequence against the real conjugation and adjoint branches}
Each row and column selects a sector. Their intersections are
disjoint within each table. The first table projects
\cref{fig:Euler-spectral-adjoint,fig:Euler-two-spectral-adjoint}
onto the indicated sectors, combining $\JS$ with the rest of $\JO$.
Every witness shown lies in $\EE$, so the same minima hold
inside the frame of \cref{fig:Euler-ER-shared}.
\begin{center}\small
\begin{tabular}{@{}lccc@{}}
\toprule Spectral sector & $\GG\setminus\mathcal J$
 & $\mathcal J\setminus\JO$ & $\JO$\\\midrule
$\GG\setminus\RR$ & $\wmat{030B|-}[3]$ & $\wmat{031B|S}[2]$ & $\wmat{033B|B}[2]$\\
$\RR\setminus\QQ$ & $\wmat[2]{130B|-}[3]$ & $\wmat{231B|S}[2]$ & $\wmat{233B|B}[2]$\\
$\QQ\setminus\HH$ & $\wmat{330B|-}[3]$ & $\wmat{331B|S}[2]$ & $\wmat{433B|B}[2]$\\
$\HH$ & I & I & $\wmat{533B|B}[2]$\\\bottomrule
\end{tabular}
\end{center}
The first column is I throughout at $n=2$ because $\mathcal J=\GG$.
The two universal I entries follow from $\HH\subseteq\JO$.
The last row includes $\RSym$, witnessed by the identity in every
size. Its displayed witness also certifies $\HH\setminus\RSym$.
For the separate $\JS$ test and all main-sequence depths see
\cref{tab:gi-rj-full}.

The next table retains both $\HH$ and $\RSym$ in
\cref{fig:Euler-two-spectral-PT,fig:Euler-ER-spectral-low,fig:Euler-ER-spectral-high,fig:Euler-spectral-PT}.
It combines the two sectors outside $\PP$. Their separate entries
are given below and in \cref{tab:gi-re-full}.
\begin{center}\small
\begin{tabular}{@{}lccc@{}}
\toprule Spectral sector & $\GG\setminus\PP$
 & $\PP\setminus\PTO$ & $\PTO$\\\midrule
$\GG\setminus\RR$ & $\wmat[2]{003S|S}[2]$ & $\wmat{021S|S}[2]$ & $\wmat{033B|B}[2]$\\
$\RR\setminus\QQ$ & $\wmat{201S|B}[2]$ & $\wmat{221S|S}[2]$ & $\wmat{233B|B}[2]$\\
$\QQ\setminus\HH$ & $\wmat{3000|3}[3]$ & $\wmat[2]{321S|S}[2]$ & $\wmat{433B|B}[2]$\\
$\HH\setminus\RSym$ & $\wmat{503S|S}[3]$ & I & $\wmat{533B|B}[2]$\\
$\RSym$ & I & I & $\diag(1,2)[2]$\\\bottomrule
\end{tabular}
\end{center}
At $n=2$ the first-column entries in the $\QQ\setminus\HH$ and
$\HH\setminus\RSym$ rows become I, since $\QQ\subseteq\PP$ and
$\HH\subseteq\PTO$. The remaining I entries hold in every dimension:
$\HH\cap\PP=\HH\cap\PTO$ and $\RSym\subseteq\PTO$.
Thus $(\QQ\cap\PP)\setminus\PTO$ is nonempty for $n\geq2$ and
contains no Hermitian matrix.

\subsubsection{The adjoint branch against PT and real invertibility}
The next two tables project
\cref{fig:Euler-two-adjoint-PT,fig:Euler-adjoint-PT,fig:Euler-ER-adjoint-high}
onto the same three adjoint sectors. The first distinguishes
orthogonal parity within $\PP$.
\begin{center}\small
\begin{tabular}{@{}lccc@{}}
\toprule Adjoint sector & $\GG\setminus\PP$
 & $\PP\setminus\PTO$ & $\PTO$\\\midrule
$\GG\setminus\mathcal J$ & $\wmat{0000|-}[3]$
 & $\wmat[2]{3200|-}[3]$ & $\wmat{330B|-}[3]$\\
$\mathcal J\setminus\JO$ & $\wmat{201S|B}[2]$ & $\wmat[2]{321S|S}[2]$ & $\wmat{331B|S}[2]$\\
$\JO$ & $\wmat{013B|B}[2]$ & $\wmat{323S|S}[2]$ & $\wmat{433B|B}[2]$\\\bottomrule
\end{tabular}
\end{center}
The second distinguishes real invertibility outside $\PP$.
\begin{center}\small
\begin{tabular}{@{}lccc@{}}
\toprule Adjoint sector & $\GG\setminus\EE$
 & $\EE\setminus\PP$ & $\PP$\\\midrule
$\GG\setminus\mathcal J$ & $\wmat{0000|-}[3]$
 & $\wmat{0100|-}[3]$ & $\wmat{330B|-}[3]$\\
$\mathcal J\setminus\JO$ & $\wmat{201S|B}[2]$ & $\wmat{011S|S}[2]$ & $\wmat{331B|S}[2]$\\
$\JO$ & $\wmat[2]{003S|S}[2]$ & $\wmat{013B|B}[2]$ & $\wmat{433B|B}[2]$\\\bottomrule
\end{tabular}
\end{center}
In both tables the entire first row is I at $n=2$ and every other
entry is W there. All entries are W for every $n\geq3$.
Neither table imposes a real-spectrum condition. For the simultaneous
refinement by all values of $e$ and $j$ see \cref{tab:gi-ej-full}.

\subsubsection{Real invertibility and the dimension-sensitive spectral gaps}
The following projection of
\cref{fig:Euler-two-spectral-PT,fig:Euler-ER-spectral-low,fig:Euler-ER-spectral-high,fig:Euler-spectral-PT}
separates $\EE\setminus\PP$ from $\GG\setminus\EE$.
\begin{center}\small
\begin{tabular}{@{}lccc@{}}
\toprule Spectral sector & $\GG\setminus\EE$
 & $\EE\setminus\PP$ & $\PP$\\\midrule
$\GG\setminus\RR$ & $\wmat[2]{003S|S}[2]$ & $\wmat{013B|B}[2]$ & $\wmat{033B|B}[2]$\\
$\RR\setminus\QQ$ & $\wmat{201S|B}[2]$ & $\wmat{210B|-}[6]$ & $\wmat{233B|B}[2]$\\
$\QQ$ & $\wmat{503S|S}[3]$ & $\wmat{310B|-}[6]$ & $\wmat{433B|B}[2]$\\\bottomrule
\end{tabular}
\end{center}
The two middle-column real-spectrum cells are I for $n\leq5$
and W for $n\geq6$, by \cref{lem:ER-negative-four-parity,prop:ER-six-separations}. The $\QQ\setminus\EE$ cell
is I at $n=2$ and W from $n=3$. All other displayed cells are W
for every $n\geq2$.

Adding any of the three adjoint requirements preserves the
size-six threshold. By \cref{prop:ER-shared-six-sharp}, all six
differences
\[
 (\mathcal L\cap\EE\cap\mathcal A)\setminus\PP,\qquad
 \mathcal L\in\{\QQ,\RR\},\quad
 \mathcal A\in\{\mathcal J,\JO,\JS\},
\]
are I through five and W from six. The witness $\wmat{313B|B}$
lies in $\QQ\cap\JS$ and works in all six. The defective
$\wmat{213B|B}$ works for $\mathcal L=\RR\setminus\QQ$ as well.
Requiring $\HH$ raises the minimum to eight by
\cref{thm:ER-H-seven-collapse,ex:ER-H-eight}.

\subsubsection{Antiunitary projections and their refinements}
The diagrams show both arms. The following tables isolate selected
differences involving $\UA$ and $\US$, giving excluded sizes and
a witness at the first possible size. For the full $(s,u),(e,u)$
and $(j,u)$ pairs see
\cref{tab:gi-ru-full,tab:eu-full,tab:gi-ju-table}.
The two-diamond comparison in
\cref{fig:Euler-U-V,fig:Euler-U-V-exterior} is refined in
\cref{tab:gi-uv-full,prop:gi-uv-split}.

\paragraph{Main sequence and antiunitary branch.}
\Cref{fig:Euler-R-U} leaves the adjoint tests free.
\begin{center}\small
\begin{tabularx}{\linewidth}{@{}Xll@{}}
\toprule Signed region & I & W\\\midrule
$(\QQ\cap\UA)\setminus\US$ & $n\leq7$ & $\wmat{320O|-}[8]$\\
$((\RR\setminus\QQ)\cap\UA)\setminus\US$ & $n\leq7$ & $\wmat{121O|S}[8]$\\
$(\QQ\cap\US)\setminus\HH$ & $n=1$ & $\wmat{433B|B}[2]$\\
$(\RR\setminus\QQ)\cap\US$ & $n=1$ & $\wmat{233B|B}[2]$\\
$\QQ\setminus\UA$ & $n\leq2$ & $\wmat{3200|S}[3]$\\
$\US\setminus\RR$ & $n=1$ & $\wmat{033B|B}[2]$\\\bottomrule
\end{tabularx}
\end{center}
The first two rows use \cref{prop:real-spectrum-unitary-square-gap}.
The triangular PT witness $\wmat{3200|S}$ comes from
\eqref{eq:UA-PT-separation-three}.

\paragraph{Real conjugation and antiunitary branches.}
In \cref{fig:Euler-E-U,fig:Euler-junction-PT-US}
the real and antiunitary tests can use different witnesses.
\begin{center}\small
\begin{tabularx}{\linewidth}{@{}Xll@{}}
\toprule Signed region & I & W\\\midrule
$(\PP\cap\UA)\setminus\US$ & $n\leq3$ & $\wmat[\mathrm c]{022O|B}[4]$\\
$(\EE\cap\UA)\setminus\US$ & $n\leq3$ & $\wmat{013O|B}[4]$\\
$(\PP\cap\US)\setminus\PTO$ & $n=1$ & $\wmat{321S|S}[2]$\\
$(\EE\cap\US)\setminus\PP$ & $n=1$ & $\wmat{013B|B}[2]$\\
$\US\setminus\EE$ & $n=1$ & $\wmat{003S|S}[2]$\\
$\PP\setminus\UA$ & $n\leq2$ & $\wmat{3200|S}[3]$\\
$(\EE\cap\HH)\setminus\PP$ & $n\leq7$ & $\wmat{513B|B}[8]$\\\bottomrule
\end{tabularx}
\end{center}
The first row uses \cref{prop:PT-unitary-square-gap} and the last
uses \cref{thm:ER-H-seven-collapse,ex:ER-H-eight}.
In the second row $\wmat{013O|B}$ lies in $\EE\setminus\PP$.

\paragraph{Adjoint and antiunitary branches.}
\Cref{fig:Euler-J-U} distinguishes $\mathcal J,\JO,\JS$.
With the spectrum unrestricted,
the square gap begins at four for each adjoint class.
\begin{center}\small
\begin{tabularx}{\linewidth}{@{}Xll@{}}
\toprule Signed region & I & W\\\midrule
$(\mathcal J\cap\UA)\setminus\US$ & $n\leq3$ & $\wmat{013O|B}[4]$\\
$(\JO\cap\UA)\setminus\US$ & $n\leq3$ & $\wmat{013O|B}[4]$\\
$(\JS\cap\UA)\setminus\US$ & $n\leq3$ & $\wmat{013O|B}[4]$\\
$\UA\setminus(\US\cup\mathcal J)$ & $n\leq5$ & $\wmat{010O|-}[6]$\\
$\JO\setminus\UA$ & $n\leq3$ & $\wmat{3030|-}[4]$\\
$\JS\setminus\UA$ & $n\leq3$ & $\wmat{3030|-}[4]$\\
$\US\setminus\mathcal J$ & $n\leq2$ & $\wmat{130B|-}[3]$\\
$(\mathcal J\cap\US)\setminus\JO$ & $n=1$ & $\wmat{331B|S}[2]$\\
$(\JO\cap\US)\setminus\JS$ & $n=1$ & $\wmat{032B|B}[2]$\\
$(\JS\cap\US)\setminus\HH$ & $n=1$ & $\wmat{433B|B}[2]$\\\bottomrule
\end{tabularx}
\end{center}
The first three rows share a witness of depth $j=3$ in
\cref{sec:branch-pair-J-U}. The last two rows split
$(\JO\cap\US)\setminus\HH$ at the $\JS$ boundary.
For real spectrum, \cref{thm:adjoint-antiunitary-eight}
raises the first three thresholds to eight.

\paragraph{Complex-symmetric refinement.}
Restricting to $\CSym$ relates the antiunitary gap to orthogonal parity.
\begin{center}\small
\begin{tabularx}{\linewidth}{@{}Xll@{}}
\toprule Signed region & I & W\\\midrule
$(\CSym\cap\UA)\setminus\US=\loc{0010|3}\setminus \loc{0300|3}$
 & $n\leq3$ & $\wmat{012O|3}[4]$\\\bottomrule
\end{tabularx}
\end{center}
The witness $\wmat{012O|3}$ is given in
\eqref{eq:intersection-four-obstruction}. The reduction and sharp
threshold follow from \cref{prop:symmetric-US-parity}.

\subsubsection{Region counts for the two diamonds}
\label{sec:Euler-V-ledger}
Each entry counts distinct membership patterns in one panel, even
when the same pattern appears in several pieces. The columns refer
to the dimension ranges printed in each figure. A dash means that
the figure has only three panels. At size one all tests within
$\GG$ hold, so there is just one pattern.
\begin{center}\small
\begin{tabular*}{.98\linewidth}{@{\extracolsep{\fill}}llrrrrl@{}}
\toprule
Comparison & Figure & (a) & (b) & (c) & (d) & Exact pairs\\\midrule
$(s,u)$ & \cref{fig:Euler-R-U} & 8 & 12 & 14 & 18 & \cref{tab:gi-ru-full}\\
$(s,v)$ & \cref{fig:Euler-R-V} & 11 & 15 & 21 & -- & \cref{tab:gi-rv-full}\\
$(e,u)$ & \cref{fig:Euler-E-U} & 7 & 11 & 17 & 18 & \cref{tab:eu-full}\\
$(e,v)$ & \cref{fig:Euler-E-V} & 9 & 14 & 15 & 23 & \cref{tab:gi-ev-full}\\
$(j,u)$ & \cref{fig:Euler-J-U} & 7 & 11 & 21 & 23 & \cref{tab:gi-ju-table}\\
$(j,v)$ & \cref{fig:Euler-J-V} & 6 & 10 & 15 & 23 & \cref{tab:gi-jv-table}\\
$(u,v)$ in $\mathcal F$ & \cref{fig:Euler-U-V} & 4 & 8 & 12 & 16 & \cref{tab:gi-uv-full}\\
$(u,v)$ outside $\mathcal F$ & \cref{fig:Euler-U-V-exterior} & 5 & 7 & 9 & -- & \cref{tab:gi-uv-full}\\\bottomrule
\end{tabular*}
\end{center}
The exact pairs locate the witnesses. To recover a panel count, keep
only the displayed tests and take the least size in each group of
matching full codes. The main-sequence panels suppress $\Nzero,\QD$.
The $(e,u)$ and $(j,u)$ panels also distinguish $\HH,\RSym$, so a
single exact pair can contribute several regions. For $(e,v)$ and
$(j,v)$ the panels give the exact pairs themselves. In both comparisons
$\wmat{012O|3}$ places a complex-symmetric matrix in $\EE\setminus\PP$
and $\JO\setminus\JS$ for the first time at four.

For the last two rows, $\mathcal F=\UA\cap\VT$. Add the counts for
the same \emph{size}, since the two rows change at different sizes.
Inside $\GG$ the two parents and four arms give
\[
\begin{array}{c|ccccccc}
 n & 1 & 2 & 3 & 4\text{--}5 & 6\text{--}7 & 8\text{--}9 & \geq10\\\hline
 \text{patterns} & 1 & 4 & 9 & 13 & 15 & 21 & 25
\end{array}
\]
The change at six occurs entirely outside $\mathcal F$.
The last four patterns lie in
$(\UA\setminus\US)\cap(\VT\setminus\VS)$ by
\eqref{eq:gi-double-skew}. Resolving $\CSym$ as well gives the
$28$ pairs of \cref{thm:gi-uv-full}. For the additional split by
$\PTO$ see \cref{prop:gi-uv-split}.

\subsubsection{Junction minima}
\label{sec:four-chain-complete-ledger}
For \cref{fig:Euler-junction-union}, the exterior of
$\RR\cup\EE\cup\mathcal J\cup\UA$ inside $\GG$ is I for $n\leq2$
and W for $n\geq3$ by $\wmat{0000|-}$.
In the bit order $\RR,\EE,\mathcal J,\UA$,
\cref{tab:junction-four-witnesses,thm:junction-sixteen} give all
sixteen minima. One pattern first occurs at size one, three at two,
eight at three and four at four. The cumulative counts are
$1,4,12,16$. Other memberships may be imposed using
\cref{cor:catalogue-projection-rule}.
The distinct sets from all nonempty selections at each of the
eleven junctions are counted in \cref{cor:junction-selections}.

For \cref{fig:Euler-junction-real}, both differences start at
two by $\wmat{013S|S}$. In \cref{fig:Euler-junction-PT-US}(a),
$(\PP\cap\US)\setminus\PTO$ first occurs at two by $\wmat{321S|S}$.
In panel (b), $(\PP\cap\US\cap\UO)\setminus\PTO$ first occurs at
four by $\wmat{023B|B}$. \Cref{tab:eu-full} gives the fourteen
attainable $(e,u)$ pairs and their first sizes.
For the shared \cref{fig:Euler-junction-real-symmetric}, $\US\setminus(\HH\cup\PTO)$
is I at $n=1$ and W from $n=2$, again by $\wmat{321S|S}$. The separate
region $\UA\setminus\US$ in \cref{fig:Euler-J-U} is I
through $n=3$ and W from $n=4$ by $\wmat{013O|B}$.

In \cref{fig:Euler-junction-H-common}, $\wmat{433B|B}$ belongs
to both displayed overlaps outside $\HH$ from size two. At one
both overlaps equal $\HH$ by \cref{prop:hierarchy-H-common-gap}.
For the sixteen patterns in panel (b),
\cref{tab:H-neighbour-patterns} gives the minima both in $M_n(\C)$
and inside $\GG$. In panel (a) the three pair-only
sectors start at $4,2,2$ in the order of \cref{tab:junction-H-witnesses}.
The non-Hermitian and Hermitian parts of the triple start at $2$ and
$1$. In particular $\wmat{331B|S}$ excludes $\JO$ at size two.
Excluding the larger class $\mathcal J$ from $\QQ\cap\UA$
requires size three, as shown in \cref{sec:RU-adjoint-exclusion}.
Also in \cref{fig:Euler-junction-real-symmetric},
$(\HH\cap\PTO)\setminus\RSym$ is W for $n\geq2$ by
$\wmat{533B|B}$. The real-symmetric difference is I at $n=1$.
In \cref{fig:Euler-junction-transpose}(a), $\wmat{233B|B}$
separates $\VS$ from $\HH\cup\CSym$ from two. In panel (b)
the triple is always $\RSym$, and the two strict pairwise
differences start at two by \cref{prop:hierarchy-real-symmetric-gap}.

\subsubsection{The six adjoint-filtered square gaps}
For $\mathcal A\in\{\mathcal J,\JO,\JS\}$ and
$\mathcal L\in\{\QQ,\RR\setminus\QQ\}$, put
\begin{equation}
 \mathcal D(\mathcal A,\mathcal L)
   :=(\mathcal A\cap\mathcal L\cap\UA)\setminus\US.
 \label{eq:filtered-square-gaps}
\end{equation}
By \cref{thm:adjoint-antiunitary-eight}, both spectral layers
have the same threshold at each adjoint level.
\begin{center}\small
\begin{tabularx}{\linewidth}{@{}Xll@{}}
\toprule Region & I & W\\\midrule
$\mathcal D(\mathcal J,\QQ)$ & $n\leq7$ & $\wmat{313O|B}[8]$\\
$\mathcal D(\JO,\QQ)$ & $n\leq7$ & $\wmat{313O|B}[8]$\\
$\mathcal D(\JS,\QQ)$ & $n\leq7$ & $\wmat{313O|B}[8]$\\
$\mathcal D(\mathcal J,\RR\setminus\QQ)$ & $n\leq7$ & $\wmat{113O|B}[8]$\\
$\mathcal D(\JO,\RR\setminus\QQ)$ & $n\leq7$ & $\wmat{113O|B}[8]$\\
$\mathcal D(\JS,\RR\setminus\QQ)$ & $n\leq7$ & $\wmat{113O|B}[8]$\\\bottomrule
\end{tabularx}
\end{center}
Both witnesses have $j=3$ and $u=\cirdepth$. Thus the same
matrix works at all three adjoint levels within each spectral
layer. In particular the middle inclusion in
\eqref{eq:UAp-shared-spectral-chain} is equality through seven
and strict from eight. For each $\mathcal A$ the union of the two
layers gives the difference with unrestricted real spectrum,
again with first size eight.

\section{Completeness and minimum dimensions}
\label{sec:chapter-three-open-ledger}
The hierarchy determines which classes contain a given class.
\Cref{thm:hierarchy-complete} supplies families witnessing all
failed inclusions at once, and \cref{thm:optimal-separation}
proves their optimality. The catalogue lets us minimize the
list for each starting class separately. We summarize the results,
compare these minima, and close with a question about limits that
requires information beyond the code.

\paragraph{Classification results.}
\begin{center}\small
\begin{tabularx}{\linewidth}{@{}>{\raggedright\arraybackslash}p{.25\linewidth}X@{}}
\toprule Scope & Result and proof\\\midrule
Inclusion order &
\Cref{main:order,thm:hierarchy-complete} settle all $210$ pairs.
From size eight the $28$ covers generate $83$ strict inclusions.\\
Shared family &
\Cref{thm:optimal-separation} gives $b(1)=1$, $b(2)=9$,
$b(3)=8$ and $b(n)=9$ for $n\geq4$. All sizes together need
sixteen base matrices. Within this collection each optimal
sublist is unique by \cref{cor:optimal-unique}.\\
Individual classes &
\Cref{tab:all-class-dimensions,sec:membership-algorithms} give
dimensions and tests for all twenty-one classes.
\Cref{thm:closure-list,prop:closure-dimensions} give their Euclidean
closures and the dimensions of the six sets of added points
whenever nonempty.\\
Two diamonds &
All internal regions and the common-witness criterion are settled in
\cref{prop:diamond-U,prop:diamond-V,prop:diamond-common-witness}.\\
Eleven junctions &
\Cref{tab:junction-map,cor:junction-selections} settle the six unions,
five intersections and the local selection counts. All sixteen patterns
at each of $\GG$ and $\HH$ have sharp minima in
\cref{tab:junction-four-witnesses,tab:H-neighbour-patterns},
proved in \cref{sec:four-chain-classification,sec:H-neighbour-patterns}.\\
Pairs and exterior &
The ten comparisons in \cref{tab:gi-coverage} give every attainable
pair of coordinates in $\GG$ and its minimum size. The last four
$(u,v)$ positions first occur at ten. \Cref{tab:gi-ambient}
settles all twelve positions outside $\GG$.\\
Positive intersections &
\Cref{sec:pair-coverage-index,sec:membership-algorithms} cover
all $210$ pairs and all $2^{21}-1$ nonempty selections by
conjunction of their tests. \Cref{thm:positive-586} distinguishes
the $586$ intersections that persist from size eight.\\
Exact patterns &
\Cref{main:patterns} gives the minimum size of each pattern.
The two scalar cases and
\cref{thm:full-two-43,thm:full-three-110,thm:full-four-182,cor:full-five-187,thm:full-six-242,thm:full-eight-453}
cover sizes one through nine.
\Cref{thm:late-thirteen,thm:stable-587,thm:final-minima,cor:full-all-sizes}
give all remaining minima. All $587$ patterns first coexist
at sixteen.\\
Arbitrary regions &
\Cref{cor:catalogue-projection-rule} decides nonemptiness, the first
dimension, inclusion and equality for any Boolean combination of
the twenty-one memberships, including all Euler regions.\\
One starting class &
\Cref{prop:J-separation-choices} gives the $4\to3\to1$ minima for
$\mathcal J$ at $n\geq4$. \Cref{cor:single-separator} gives
$\sigma_n(X)$ for every class and size. By \cref{cor:PT-separation-cost},
including a single $\PP$ separator in a shared family costs one
extra matrix at $n\geq2$.\\
\bottomrule
\end{tabularx}
\end{center}

\Needspace{23\baselineskip}
\paragraph{Size by size.}\label{tab:full-size-ledger}
The first count gives the number of codes introduced at the
indicated size. The next three give the cumulative
counts outside and inside $\GG$ and their sum. The last column
counts distinct positive intersections.
\begin{center}\small
\begin{tabular*}{.98\linewidth}{@{\extracolsep{\fill}}lrrrrr@{}}
\toprule
$n$ & New codes & Outside $\GG$ & Inside $\GG$ & Total & Positive intersections\\\midrule
$1$ & 2 & 1 & 1 & 2 & 2\\
$2$ & 41 & 3 & 40 & 43 & 57\\
$3$ & 67 & 4 & 106 & 110 & 124\\
$4$ & 72 & 8 & 174 & 182 & 201\\
$5$ & 5 & 8 & 179 & 187 & 201\\
$6$ & 55 & 8 & 234 & 242 & 250\\
$7$ & 0 & 8 & 234 & 242 & 250\\
$8$ & 211 & 10 & 443 & 453 & 586\\
$9$ & 1 & 10 & 444 & 454 & 586\\
$10$ & 70 & 12 & 512 & 524 & 586\\
$11$ & 1 & 12 & 513 & 525 & 586\\
$12$ & 40 & 12 & 553 & 565 & 586\\
$13$ & 0 & 12 & 553 & 565 & 586\\
$14$ & 16 & 12 & 569 & 581 & 586\\
$15$ & 0 & 12 & 569 & 581 & 586\\
$16$ & 6 & 12 & 575 & 587 & 586\\
$\geq17$ & 0 & 12 & 575 & 587 & 586\\\bottomrule
\end{tabular*}
\end{center}
Positive intersections stabilize at eight. The last pair minima
and the exterior count stabilize at ten. The full catalogue
stabilizes at sixteen. The $211$ new codes at eight give the
largest increase in any single dimension.

\subsection{Shortest separating lists for individual classes}
\label{sec:shortest-separators}
One matrix can witness failed inclusions for several classes.
How many witnesses suffice for just one class? The answer can
depend on which matrices we are allowed to use.

Fix a class $X$ and size $n$. A nonempty list $A_1,\ldots,A_k$ in
$X$ \emph{separates $X$} if for every class $Y$ with
$X\not\subseteq Y$ at size $n$ some $A_i$ lies outside $Y$.
Write $\sigma_n(X)$ for the least such $k$ when the matrices
are chosen freely. Recall from \cref{thm:optimal-separation} that
$b(n)$ is the minimum size of a family witnessing every failed
inclusion. If every class must also be represented, the minimum is
$b_+(n)=b(n)+1$. Here even $\RSym$ needs a nonempty list, so
\[
 \max_{X\in\mathfrak C}\sigma_n(X)
 \ \leq\ b_+(n)\ \leq\
 \sum_{X\in\mathfrak C}\sigma_n(X).
\]
Indeed, restricting a family counted by $b_+(n)$ to $X$ gives a
separating list for $X$. Conversely, the union of one shortest
list for each class represents every label and witnesses every
failed inclusion.

Recall that $M(A)$ lists the labels of classes containing $A$.
By \cref{thm:hierarchy-complete}, the labels reachable from $X$
at size $n$ form $F_n(X)=\{Y\in\mathfrak C:X\subseteq Y\}$,
including $X$ itself. For a nonempty list in $X$ we have
\begin{equation}
 A_1,\ldots,A_k\text{ separate }X
 \quad\Longleftrightarrow\quad
 \bigcap_{i=1}^k M(A_i)=F_n(X).
 \label{eq:minimum-separation}
\end{equation}
Indeed, membership in $X$ forces every label on the right.
An extra label $Y$ survives the intersection precisely when
the list contains no counterexample to $X\subseteq Y$.

\Needspace{14\baselineskip}
\begin{proposition}[Three choices of witnesses for the adjoint class]
\label{prop:J-separation-choices}
For $n\geq4$ the minimum length of a list separating $\mathcal J$
falls from four to three to one as the choice widens.
\[
\begin{array}{lcl}
 \text{Allowed matrices} & \text{Minimum} & \text{An attaining list}\\ \hline
 B_i^{(n)},\ i\in\mathcal I_n & 4 & B_9,B_{10},B_{14},B_{15}\\
 B_i^{(n)},\ i\in\mathcal D_n & 3 & B_3,B_7,B_{15}\\
 \text{Any }n\times n\text{ matrix in }\mathcal J & 1 & \wmat{0010|-}\text{ extended to size }n
\end{array}
\]
Here $\mathcal I_n$ is the optimal sublist in \cref{tab:optimal-sublists}
and $\mathcal D_n$ consists of all eligible indices in
\cref{tab:optimal-separators}. The first two minima refer to
these particular collections. We suppress the superscript $(n)$
in the lists and below.
\end{proposition}

\begin{proof}
For $n\geq4$ the only forced labels are
$F=F_n(\mathcal J)=\{\mathcal J,\GG,\CC\}$.
Thus each of $\JO,\EE,\UA,\RR$ must be absent from at least
one member of any separating list. For a set $I$ of eligible
indices put
\[
 W_I(Y)=\{i\in I:B_i^{(n)}\in\mathcal J\setminus Y\}.
\]
A separating sublist must meet all four sets $W_I(Y)$.
Read the $j$ coordinate first in \cref{tab:optimal-separators}
to retain precisely the matrices in $\mathcal J$. Removing
those in $Y$ gives the following sets, unchanged by the scalar
extension in \cref{sec:witness-extension-rule}.
\[
\begin{array}{c|cccc}
 I & W_I(\JO)&W_I(\EE)&W_I(\UA)&W_I(\RR)\\\hline
 \mathcal I_n,\ 4\leq n\leq7 &\{9\}&\{10\}&\{15\}&\{8,14\}\\
 \mathcal I_n,\ n\geq8 &\{9\}&\{10\}&\{15\}&\{14,16\}\\
 \mathcal D_n,\ n\geq4 &\{3,6,9\}&\{3,7,10\}&\{15\}&
       \{4,7,8,14,16\}\cap\mathcal D_n
\end{array}
\]
The intersection in the last entry omits $16$ until size eight.

\emph{The optimal shared sublist.}
In either of the first two rows the four sets are pairwise
disjoint, so at least four matrices are necessary. To check
sufficiency against \emph{all} labels, the codes give
\[
 M(B_9)\cap M(B_{10})\cap M(B_{15})=F\cup\{\RR,\Nzero\}.
\]
Since $B_{14}$ lies in $\mathcal J$ but outside $\RR$ and
$\Nzero\subseteq\RR$, adjoining $B_{14}$ leaves exactly $F$.
This proves the first minimum by \eqref{eq:minimum-separation}.

\emph{All eligible base matrices.}
In the last row $B_3$ can now serve both $\mathcal J\setminus\JO$
and $\mathcal J\setminus\EE$. The sets for $\JO,\UA,\RR$
are still pairwise disjoint, so two matrices cannot suffice.
For attainment, the common labels of $B_3$ and $B_7$ are
\[
 M(B_3)\cap M(B_7)=F\cup\{\UA,\US,\VT,\VS\}.
\]
The matrix $B_{15}$ belongs to $\mathcal J$ and to neither
$\UA$ nor $\VT$. Since $\US\subseteq\UA$ and $\VS\subseteq\VT$,
it removes all four extra labels. This proves the second minimum.

\emph{Unrestricted choice.}
A list must be nonempty. At size four the matrix
$C=\wmat{0010|-}$ constructed in \eqref{eq:gi-jv-four} has
$j=1$ and lies outside $\RR,\EE,\UA,\VT$. Its only labels are
therefore $\mathcal J,\GG,\CC$. For $n>4$ adjoin $n-4$ distinct
real scalars outside its spectrum. The resulting matrix keeps
the same code by \cref{sec:witness-extension-rule}, and $F_n(\mathcal J)$
is constant for $n\geq4$. Hence \eqref{eq:minimum-separation}
gives $\sigma_n(\mathcal J)=1$ throughout this range.
\end{proof}

The last step uses a matrix whose memberships are exactly the
forced ones. The catalogue lets us test whether such a matrix
exists for each of the twenty-one classes.

\Needspace{12\baselineskip}
\begin{corollary}[Sharp size threshold for a single separating matrix]
\label{cor:single-separator}
For every $n\geq6$ and each of the twenty-one classes $X$, there
is a matrix in $X$ belonging to exactly the classes that contain
$X$ at that size. In every dimension, $\sigma_n(X)=1$ except
in the following cases, where $\sigma_n(X)=2$:
\[
\begin{array}{c|l}
 n & X\\\hline
 2 & \RR,\ \Nzero,\ \JO,\ \UO\\
 3 & \JO,\ \UO\\
 4,5 & \UA,\ \UO
\end{array}
\]
In particular, six is the least uniform threshold.
\end{corollary}

\begin{proof}
\emph{Step 1. Translate the condition into a minimum size.}
Let $w_n(X)$ denote the pattern prescribing the labels in $F_n(X)$
and excluding every other one. As in \cref{cor:catalogue-projection-rule},
write $m_{21}(w)$ for the first size realizing $w$, with value
$\infty$ if $w$ never occurs. By \eqref{eq:minimum-separation}
and persistence in \cref{main:patterns,sec:witness-extension-rule},
\begin{equation}
 \sigma_n(X)=1\quad\Longleftrightarrow\quad m_{21}(w_n(X))\leq n.
 \label{eq:one-separator}
\end{equation}
Here $n$ fixes the label set first. We then search for that
\emph{same} pattern across sizes. It need not still be the
pattern forced by $X$ when the size changes.

\emph{Step 2. Determine all single-matrix cases.}
At size one the real scalar $[0]$ separates each of the
seventeen real-scalar classes, and $[\mathrm i]$ separates
each of the four transpose classes. For $n\geq2$, start with
the seventeen classes in \cref{tab:separation-targets}.
For each $X$, follow the arrows of \cref{main:order} and record
the deepest forced level on each chain and every forced arm of
each diamond. For $n\geq4$ there are only two ways to reach the
transpose branch from these classes, via $\HH\subseteq\VS$ or
$\RSym\subseteq\CSym$. Both force $\VS$ since $\CSym\subseteq\VS$.
Hence losing the reverse arrow $\VT\subseteq\VS$ at eight has
no effect on the last column.

\begin{table}[!htbp]
\centering\small
\caption{Forced patterns $w_n(X)$ for the seventeen classes off the
transpose branch. A single matrix suffices exactly when the
bracketed minimum is at most $n$.}
\label{tab:separation-targets}
\renewcommand{\arraystretch}{1.23}
\begin{tabular*}{.93\linewidth}{@{\extracolsep{\fill}}lccc@{}}
\toprule
$X$ & $n=2$ & $n=3$ & $n\geq4$\\\midrule
$\CC$ & $\wcode{001S|S}[2]$ & $\wcode{0000|-}[3]$ & $\underline{(\CC\setminus\GG\mid\varnothing)}[4]$\\
$\GG$ & $\wcode{001S|S}[2]$ & $\wcode{0000|-}[3]$ & $\wcode{0000|-}[3]$\\
$\RR$ & $\wcode{101S|S}[3]$ & $\wcode{1000|-}[3]$ & $\wcode{1000|-}[3]$\\
$\Nzero$ & $\wcode{201S|S}[3]$ & $\wcode{2000|-}[3]$ & $\wcode{2000|-}[3]$\\
$\QQ$ & $\wcode{321S|S}[2]$ & $\wcode{3000|-}[3]$ & $\wcode{3000|-}[3]$\\
$\QD$ & $\wcode{421S|S}[2]$ & $\wcode{4000|-}[3]$ & $\wcode{4000|-}[3]$\\
$\HH$ & $\wcode{533B|B}[2]$ & $\wcode{503S|S}[3]$ & $\wcode{503S|S}[3]$\\
$\RSym$ & $\wcode{633B|3}[1]$ & $\wcode{633B|3}[1]$ & $\wcode{633B|3}[1]$\\\midrule
$\EE$ & $\wcode{011S|S}[2]$ & $\wcode{0100|-}[3]$ & $\wcode{0100|-}[3]$\\
$\PP$ & $\wcode{021S|S}[2]$ & $\wcode{0200|-}[3]$ & $\wcode{0200|-}[3]$\\
$\PTO$ & $\wcode{031B|S}[2]$ & $\wcode{030B|-}[3]$ & $\wcode{030B|-}[3]$\\\midrule
$\mathcal J$ & $\wcode{001S|S}[2]$ & $\wcode{001S|S}[2]$ & $\wcode{0010|-}[4]$\\
$\JO$ & $\wcode{002S|S}[4]$ & $\wcode{002S|S}[4]$ & $\wcode{0020|-}[4]$\\
$\JS$ & $\wcode{003S|S}[2]$ & $\wcode{003S|S}[2]$ & $\wcode{0030|-}[4]$\\\midrule
$\UA$ & $\wcode{001S|S}[2]$ & $\wcode{000S|-}[3]$ & $\wcode{0001|-}[6]$\\
$\US$ & $\wcode{001S|S}[2]$ & $\wcode{000S|-}[3]$ & $\wcode{000S|-}[3]$\\
$\UO$ & $\wcode{011B|S}[4]$ & $\wcode{010B|-}[5]$ & $\wcode{010O|-}[6]$\\
\bottomrule
\end{tabular*}
\end{table}

For example, at $n=2$ membership in $\RR$ forces $\GG,\CC$,
hence $\mathcal J,\UA,\US$, and every matrix belongs to both
$\VT$ and $\VS$. There are no further reachable labels.
The resulting $\wcode{101S|S}$ is absent at two and present at
three. At three the pattern forced by $\RR$ itself has changed
to $\wcode{1000|-}$, also first attained at three.

For the brackets in the table, compare the scalar cases and
\cref{tab:full-two-integers,tab:three-full-codes,tab:four-full-codes,tab:six-full-codes},
using \cref{cor:full-five-187} for the intervening size five and
\cref{tab:gi-ambient} for the exterior position. These lists
include all codes at their stated sizes, so absence from every
earlier list gives the required lower bound.

\Needspace{10\baselineskip}
The four transpose classes force only labels on their own branch.
A matrix separating any one of them by itself must lie outside $\CC$.
Using $\VT=\VS$ through size seven and the two distinct arms
from size eight, we obtain the following exact values of $v$.
\[
 \begin{array}{c|cccc}
 X & \VT & \VS & \VO & \CSym\\\hline
 2\leq n\leq7 & \sqdepth & \sqdepth & \bothdepth & 3\\
 n\geq8       & 1 & \sqdepth & \cirdepth & 3
 \end{array}
\]
By the first row of \cref{tab:gi-ambient} the respective minima
are $(2,2,2,1)$ and $(8,2,8,1)$. Each is at most $n$ in its
range. Thus every transpose class admits a single separating
matrix in every size.
\FloatBarrier

\emph{Step 3. Necessity and sufficiency of two matrices.}
The only failures of \eqref{eq:one-separator} in
\cref{tab:separation-targets} are the ten class and size pairs
listed in the corollary. For each of them the third column of
\cref{tab:separation-pairs} records the unavailable pattern.
The last two columns have minima at most $n$, so their
representatives can be enlarged to size $n$ by adjoining distinct
real scalars disjoint from the original spectrum, as in the proof
of \cref{thm:hierarchy-complete}.

\begin{table}[!htbp]
\centering\small
\caption{All exceptions to separation by one matrix. Brackets
give minimum sizes. The two right-hand patterns share exactly
the memberships in the third column.}
\label{tab:separation-pairs}
\renewcommand{\arraystretch}{1.27}
\begin{tabular*}{.96\linewidth}{@{\extracolsep{\fill}}clccc@{}}
\toprule
$n$ & $X$ & $w_n(X)$ & First matrix & Second matrix\\\midrule
$2$ & $\RR$ & $\wcode{101S|S}[3]$ & $\wcode{101S|B}[2]$ & $\wcode{121S|S}[2]$\\
$2$ & $\Nzero$ & $\wcode{201S|S}[3]$ & $\wcode{201S|B}[2]$ & $\wcode{221S|S}[2]$\\
$2,3$ & $\JO$ & $\wcode{002S|S}[4]$ & $\wcode{003S|S}[2]$ & $\wcode{032B|B}[2]$\\
$2$ & $\UO$ & $\wcode{011B|S}[4]$ & $\wcode{013B|B}[2]$ & $\wcode{031B|S}[2]$\\
$3$ & $\UO$ & $\wcode{010B|-}[5]$ & $\wcode{013B|B}[2]$ & $\wcode{030B|-}[3]$\\
$4,5$ & $\UA$ & $\wcode{0001|-}[6]$ & $\wcode{000S|-}[3]$ & $\wcode{0011|B}[4]$\\
$4,5$ & $\UO$ & $\wcode{010O|-}[6]$ & $\wcode{011O|S}[4]$ & $\wcode{030B|-}[3]$\\
\bottomrule
\end{tabular*}
\end{table}

To check the common memberships, take the smaller depth on
each of the three chains and retain on each diamond only the
labels present in both patterns. For clarity, we spell out the
labels in excess of $F_n(X)$.
\begin{itemize}[leftmargin=*,itemsep=2pt]
\item For $\RR$ and $\Nzero$ at two, the first matrix adds
only $\VO$ and the second adds $\EE,\PP$.
\item For $\JO$ at two and three, the first adds only $\JS$.
The second adds $\EE,\PP,\PTO,\UO,\VO$.
\item For $\UO$ at two, the first adds $\JO,\JS,\VO$.
At three it also adds $\mathcal J,\VT,\VS$ because these are
no longer forced. In each case the second adds only $\PP,\PTO$.
\item For $\UA$ at four and five the first adds only $\US$
and the second adds $\mathcal J,\VT,\VS,\VO$.
\item For $\UO$ at four and five the first adds
$\mathcal J,\VT,\VS$ and the second adds $\PP,\PTO,\US$.
\end{itemize}
The two sets of extra labels in each row are disjoint. Thus
\eqref{eq:minimum-separation} gives two matrices in every case
where one is impossible. In particular both $\UA$ and $\UO$
still require two at size five, proving sharpness.
\end{proof}
\FloatBarrier

The command \texttt{python anc/lookup.py -{}-check} reads
\cref{tab:separation-targets,tab:separation-pairs} and the transpose
display directly from the \LaTeX{} source. It checks the forced
patterns, first sizes and exceptional pairs against the catalogue.
The restricted minima in \cref{prop:J-separation-choices} are
checked independently by \texttt{anc/hierarchy\_checks.py}.

\paragraph{Separating PT at size three.}
Return to the pair $B_8,B_{12}$ in \cref{sec:how-separate}.
Within the collection of \cref{tab:optimal-separators} the
unique optimal sublist at three is the family of eight in
\cref{tab:optimal-sublists}, by \cref{cor:optimal-unique}.
Its members in $\PP$ are $B_8,B_9,B_{11},B_{12}$, with the
smaller matrices extended to size three. Only $B_8$ misses
$\RR$ and only $B_{12}$ misses $\UA$. Both are needed, and
their common labels are exactly $\PP,\EE,\GG,\CC$.
For $\PP$ alone the single matrix of
\eqref{eq:junction-singleton-E} suffices since
\[
 M(\wmat{0200|-})=\{\PP,\EE,\GG,\CC\}=F_3(\PP).
\]
The first two minima in \cref{prop:J-separation-choices} depend
on the displayed collection. Does a shortest family chosen freely
ever contain a matrix separating $\PP$ by itself? The next result
answers this question in every size $n\geq2$.

\begin{corollary}[The cost of including a single PT separator]
\label{cor:PT-separation-cost}
For every $n\geq2$, a smallest family witnessing all failed
inclusions and containing a matrix that separates $\PP$ by itself
has $b(n)+1$ members. Among the families witnessing all failed
inclusions with $b(n)$ matrices, the minimum length of a
sublist separating $\PP$ is two.
\end{corollary}

\begin{proof}
By \cref{tab:separation-targets}, a matrix $A$ separating $\PP$
alone exists and has code $\wcode{021S|S}$ at two and
$\wcode{0200|-}$ thereafter. In particular,
\[
 M(A)=F_n(\PP)=
 \begin{cases}
 \{\PP,\EE,\GG,\CC,\mathcal J,\UA,\US,\VT,\VS\},&n=2,\\
 \{\PP,\EE,\GG,\CC\},& n\geq3.
 \end{cases}
\]

In the lower bound of \cref{thm:optimal-separation}, $A$ misses
all five differences in \eqref{eq:optimal-spectral} because
$A\notin\RR$. It also misses $\PTO\setminus\RR$ and
$\CSym\setminus\CC$. At two and three it cannot serve
$\UO\setminus\PP$, and at two it cannot serve
$\JS\setminus\EE$. Thus the remaining matrices must still
meet nine disjoint differences at two and eight at three.

For $n\geq4$, $A\in\GG$ misses $\CC\setminus\GG$.
It also misses $\JS\setminus\RR$, all four differences in
\eqref{eq:optimal-adjoint}, and both $\QD\setminus\mathcal J$
and $\QD\setminus\UA$, since it lies in none of
$\PTO,\mathcal J,\QD$. These are precisely the additional
requirements that preclude eight matrices in the proof of
\cref{thm:optimal-separation}. The remaining family therefore
still needs at least nine members. In every case adjoining $A$
to an optimal family attains $b(n)+1$.

Finally, the optimal families of \cref{tab:optimal-sublists}
contain the following pairs after scalar extension.
\[
\begin{array}{c|ccc}
 n & 2 & 3\text{--}7 & \geq8\\\hline
 \text{Pair} & B_8,B_6 & B_8,B_{12} & B_{16},B_{12}
\end{array}
\]
In each column the common labels from \cref{tab:optimal-separators}
are exactly $F_n(\PP)$ as listed above. By
\eqref{eq:minimum-separation} two suffice, and the first assertion
excludes one.
\end{proof}

\subsection{When the closure of one region meets only part of another}
\label{sec:classification-geometry-link}
The catalogue determines when a code first occurs. Can it
also decide whether a given matrix is a limit of matrices
with a specified code? Consider
\[
 A_t=\begin{pmatrix}1&1\\t&2\end{pmatrix}\quad(0<t<1),
 \qquad A_0=\begin{pmatrix}1&1\\0&2\end{pmatrix},
 \qquad B=\begin{pmatrix}1&1\\-1&4\end{pmatrix}.
\]
All three are real, nonsymmetric and have distinct real
eigenvalues. The discriminants are $1+4t$, $1$ and $5$.
The identity supplies orthogonal parity and both antiunitary
witnesses. For a real matrix
$M=\left(\begin{smallmatrix}a&b\\c&d\end{smallmatrix}\right)$
choose a real unit vector $(x,y)$ with $(a-d)y=(b+c)x$.
Then the reflection
$O=\left(\begin{smallmatrix}x&y\\y&-x\end{smallmatrix}\right)$
satisfies $MO=OM^{\mathsf T}=OM^\dagger$, supplying the
remaining adjoint and transpose witnesses.

The positive diagonal metric $\diag(t,1)$ puts $A_t$ in
$\wcode{433B|B}$. The one-sided support of $A_0$ and the
negative off-diagonal product of $B$ exclude a positive
diagonal metric, so both have code $\wcode{333B|B}$.
Yet $A_t\to A_0$, whereas even $\overline{\QD}$ excludes $B$
by \cref{thm:closure-diag}. Hence one source code reaches
only part of a target code.

Thus an exact code suffices for every Boolean question about the
twenty-one memberships. Describing a limit within a region can
require further information about individual matrix entries.
Volume~II treats this pointwise closure problem in sizes two and three.
\Cref{chap:literature} places the classification and its size
thresholds in the context of earlier results.

\chapter{The hierarchy and its antecedents}
\label{chap:literature}
Which implications among the twenty-one conditions hold for every
matrix of a given size? Classical matrix theory answers many of the
individual questions. For example, a product of two Hermitian matrices
has a real form, and a positive definite first factor gives a real
spectrum with a complete eigenbasis. Neither statement prescribes
a unitary basis change or a parity in the original coordinates.
These extra requirements account for several distinctions
in \cref{fig:hierarchy}.

First we identify the equivalences behind the individual arrows
and examples that prevent their reversal. The sixteen matrices in
\cref{thm:hierarchy-complete} make the resulting order exhaustive.
\Cref{thm:optimal-separation} proves the sharp lower bounds for
the number of matrices required at each size and across all sizes.
We then ask which tests can succeed or fail together. The minimum
size for an exact pattern can exceed the first size at which
every prescribed pair of coordinates is attainable. After comparing
the trace tests for different equivalence problems, we return to
the distinction between separating the whole order and separating
one class.

\section{Real forms, real spectra and metrics}
\label{sec:literature}
\subsection{Similarity and the choice of metric}
\label{sec:Taussky-surveys}
Carlson \cite[Theorem~2]{Carlson} and Radjavi and Williams
\cite[Theorem~1]{RadjaviWilliams} relate a real matrix representation,
similarity to the adjoint, an invertible Hermitian intertwiner and
factorization into two Hermitian matrices. The common condition in
the present notation is $A\in\GG$. For an invertible Hermitian $S$,
the equation $AS=SA^\dagger$ gives the metric $\eta=S^{-1}$.
It also gives the factorization $A=S(\eta A)$.

Taussky \cite[pp.~176--177]{Taussky1968} relates a positive
symmetrizer for a real matrix to similarity to a symmetric matrix
and to a real spectrum with a full eigenbasis. Over $\C$ the
corresponding positive-factor statement in \cref{thm:quasi} is
\begin{equation}
 A\in\QQ\quad\Longleftrightarrow\quad
 A=SH,\qquad S=S^\dagger>0,\quad H=H^\dagger.
\end{equation}
Indeed $A^\dagger\eta=\eta A$ gives $S=\eta^{-1}$ and
$H=\eta A$. Conversely $SH$ is similar to $S^{1/2}HS^{1/2}$.
More generally the inertia of $SH$ equals that of $H$ since the
Hermitian representative is congruent to $H$
\cite[Corollary~3]{Carlson}.

For a possibly non-Hermitian $S$, the numerical range
$W(S)=\{x^\dagger Sx:\|x\|=1\}$ can serve in place of positivity.
The criterion attributed to Williams in
\cite[Sections~3--4]{Taussky1972} reads
\[
 AS=SA^\dagger,\qquad 0\notin W(S)
 \quad\Longrightarrow\quad A\in\QQ.
\]
Strict separation of the compact convex set $W(S)$ from zero
places $\mathrm{e}^{\mathrm i\theta}W(S)$ in the open right half-plane.
Then $T=(\mathrm{e}^{\mathrm i\theta}S+\mathrm{e}^{-\mathrm i\theta}S^\dagger)/2>0$.
The original equation and its adjoint give $AT=TA^\dagger$,
so $T^{-1}$ is a positive metric. For a unitary $S$ with spectrum
in an open semicircle the stronger conclusion $A=A^\dagger$ is
attributed there to Berberian. Indeed $A$ commutes with $S^2$.
Squaring is injective on this spectrum, so interpolation expresses
$S$ as a polynomial in $S^2$. Thus $AS=SA=SA^\dagger$.

\subsection{What a semidefinite intertwiner detects}
\label{sec:contribution-DH}
Drazin and Haynsworth \cite[Theorems~1--3]{DrazinHaynsworth}
measure spectral location by the maximum rank of a positive
semidefinite intertwiner. For $AS=SA^\dagger$ this rank counts
independent eigenvectors at real eigenvalues, even when the ambient
matrix is defective. In \eqref{eq:DH-rank} the construction uses
$S=XX^\dagger$ with eigenvectors as columns of $X$. In the reverse
direction write $S=P\diag(I_m,0)P^\dagger$. The first $m$ columns
of $P$ span an invariant space on which $A$ is represented by a
Hermitian matrix. The same proof for $AS=-SA^\dagger$ gives a
skew-Hermitian block. For $ASA^\dagger=S$ the first $m$ columns
of $P^{-1}AP$ instead have the form $\binom{U}{0}$ with $U$ unitary.
These two variants count independent eigenvectors on the imaginary
axis and on the unit circle, respectively.

At rank $n-1$ only one eigenvalue remains. For the real axis,
a real trace or a real nonzero determinant therefore suffices to
locate it \cite[Corollary~2]{DrazinHaynsworth}. The coefficient
version credited there to Goldberg follows by writing
$\chi_A(t)=(t-\lambda)p(t)$ with $p\in\R[t]$. If two consecutive
coefficients of $\chi_A$ are real and the higher-power one is nonzero,
a nonreal $\lambda$ would force both corresponding coefficients of
$p$ to vanish, contradicting the nonzero coefficient of $\chi_A$.
For the imaginary axis one uses $\tr A\in\mathrm i\R$ or
$\mathrm i^{-n}\det A\in\R\setminus\{0\}$. For the unit circle
one uses $|\det A|=1$.

In the family of \cite[Theorem~4]{DrazinHaynsworth}, write
$S_c=I+c\mathbf{1}\mathbf{1}^{\mathsf T}$, where $\mathbf{1}$
is the column of ones, and assume $AS_c=S_cA^\dagger$.
For $c>-1/n$ this form is positive definite and $A\in\QQ$.
At $c=-1/n$ the rank is $n-1$, so either $\tr A\in\R$ or
$\det A\in\R\setminus\{0\}$ suffices for $A\in\RR$.
The intertwining equation alone leaves one eigenvalue unrestricted.
Indeed, for $P=\mathbf{1}\mathbf{1}^{\mathsf T}/n$ and $A=\mathrm iP$,
we have $S_c=I-P$ and $AS_c=S_cA^\dagger=0$, yet $\mathrm i\in\spec A$.
Even with real trace, $A$ can be defective, as for
$\left(\begin{smallmatrix}1&1\\-1&-1\end{smallmatrix}\right)$ at $n=2$.

\subsection{Positivity of the product and positivity of the factor}
\label{sec:local-Carlson}
With $H=\eta^{-1}$ the product $AH=H(\eta A)H$ is congruent
to $\eta A$. Thus \cite[Theorem~3]{Carlson} gives precisely
the class $\Nzero$ in \cref{prop:Nzero-jordan}. An invertible
Hermitian $H$ with $AH\succeq0$ allows size-two Jordan blocks
at zero. For instance,
\begin{equation}
 N=\begin{pmatrix}0&1\\0&0\end{pmatrix},\qquad
 F=\begin{pmatrix}0&1\\1&0\end{pmatrix},\qquad
 NF=\diag(1,0)\succeq0
\end{equation}
exhibits $N\in\Nzero\setminus\QQ$.

An altogether different test imposes positivity on $H$ and
preserves rank \cite[Corollary~8(iv)]{Carlson}.
\begin{equation}
 A\in\QQ\quad\Longleftrightarrow\quad
 \exists H\succeq0:\ AH=HA^\dagger,\quad
 \rank A=\rank(AH).
 \label{eq:Carlson-semidefinite-rank}
\end{equation}
To see why the rank condition suffices, choose an orthonormal basis
with $H=\diag(H_+,0)$, $H_+>0$. Hermiticity of $AH$ forces
$A=\left(\begin{smallmatrix}B&C\\0&D\end{smallmatrix}\right)$
with $BH_+$ Hermitian. The rank equality forces $D=0$ and
$\operatorname{ran}C\subseteq\operatorname{ran}B$, so $C=BZ$.
The triangular similarity with
$\left(\begin{smallmatrix}I&-Z\\0&I\end{smallmatrix}\right)$
removes $C$, leaving $B\oplus0$. As $B$ has a positive metric,
this is diagonalizable with real spectrum. Necessity follows by
choosing the positive-definite $H$ supplied by quasi-Hermiticity.

The rank equality cannot be dropped. For example,
$A=\diag(\mathrm{i},0)$ and $H=\diag(0,1)$ give $AH=0$ with $H\succeq0$
nonzero, but $A\notin\RR$ and $\rank A\ne\rank(AH)$.

\subsection{Roots and Jordan blocks}
\label{sec:contribution-Nathanson}
For $A\in\CC$ one can test reality of the entire spectrum
without solving for a metric. The interpolation proof of the
Hermite--Sylvester criterion in \cite{Nathanson} applies to
the $r$ distinct roots $\lambda_j$ of multiplicities $m_j$ via
\begin{equation}
 Q(p)=\sum_j m_jp(\lambda_j)^2.
\end{equation}
All real roots make this nonnegative for real $p$. For a nonreal pair,
prescribe $p(\lambda)=\mathrm{i}$, $p(\lambda^{*})=-\mathrm{i}$ and zero at the other
distinct roots. Interpolation gives a polynomial of degree at
most $r-1\leq n-1$. The data respect conjugation, so the unique
polynomial of that degree has real coefficients and
$Q(p)=-2m_\lambda<0$. The power sums are $\tr(A^k)$,
as used in \cref{thm:hermite}. A repeated real root gives
a nontrivial nullspace if all the roots are real. This
criterion leaves the Jordan lengths undetermined.
\Cref{sec:support-cofactors} compares two methods that recover
exactly the extra information needed for diagonalizability.

\subsection{Positive metrics from linear equations}
\label{sec:Huhtanen-contribution}
The positive commutant in \cite[Eq.~(14)]{MostafMetric2008}
parametrizes the full metric cone in \eqref{eq:metric-commutant}.
To find a first point in the cone, one may work in the kernel
of a linear map as in Huhtanen \cite[Theorems~4.5 and~5.2]{Huhtanen2025}.
For a fixed pencil $Mx=\lambda Nx$ with $N$ invertible the equation is
\begin{equation}
 N^\dagger PM=M^\dagger PN,\qquad P=P^\dagger>0.
 \label{eq:Huhtanen-fixed-pencil}
\end{equation}
This is precisely $PC=C^\dagger P$ for $C=MN^{-1}$. In the original
state coordinates $D=N^{-1}M$ one obtains $\eta=N^\dagger PN$.
The dimension of the cone, when nonempty, is $\sum_jm_j^2$ in
terms of the eigenvalue multiplicities.
On the real vector space of Hermitian matrices, solve the linear equation
$\mathcal L(P)=\mathrm{i}(N^\dagger PM-M^\dagger PN)=0$. If
$P_1,\ldots,P_k$ span its kernel, the remaining task is
\begin{equation}
 P=\sum_{j=1}^k c_jP_j>0,\qquad c_j\in\R.
\end{equation}
Equivalently, a hyperplane strictly separates the origin from the
\emph{convex hull} of the joint numerical range
$\{(x^\dagger P_1x,\ldots,x^\dagger P_kx):\|x\|=1\}$.
One direction follows by minimizing $x^\dagger P x$ on the unit
sphere. In the other direction the coefficients of a separating
linear functional give the $c_j$. Once a positive solution is found,
$P^{1/2}CP^{-1/2}$ is Hermitian.

Definition~4.1 of \cite{Huhtanen2025} also permits an invertible
complex change of pencil basis
$(M,N)\mapsto(aM+bN,cM+dN)$. This induces a M\"obius transformation
of eigenvalues and allows spectra on a generalized circle, including
lines. For example, $M=\diag(\mathrm{i},2\mathrm{i})$, $N=I$ becomes Hermitian after
replacing $M$ with $-\mathrm{i}M$, but the original $M$ is not in $\QQ$.
This distinction matters because the hierarchy fixes the real axis.
\Cref{sec:support-metrics} treats families of observables and
explicit factors for the resulting metrics.

\section{Symmetry witnesses in fixed coordinates}
\label{sec:search-symmetry}
The Hamiltonians of Bender and Boettcher
\cite{BenderBoettcher1998} and the developments reviewed in
\cite{BenderReview2007,MostafReview} motivate the distinction
between an antilinear symmetry and the existence of a positive
inner product. Positive metrics enter both the common-observable
problem \cite{Scholtz} and quantum-mechanical constructions
\cite{BenderBrodyJones2002,BenderBrodyJonesErratum,MostafCPT}.
Here the space is finite dimensional. A change of metric and
a unitary change of basis in the original metric have different
effects on the classification.

\subsection{Real conjugation and the choice of parity}
A real representation after arbitrary similarity gives the
antilinear involution of \cref{thm:pseudo}. A diagonalizable
matrix belongs to $\GG$ exactly when each nonreal eigenvalue
and its conjugate have equal algebraic multiplicities
\cite{MostafI,MostafII,MostafIII}. For general matrices, the
numbers of Jordan blocks at the two eigenvalues must agree
at every block size
\cite{MostafJordan,MostafJordanErratum,Scolarici,Zhang,Ince}.
A real characteristic polynomial by itself only matches the
total multiplicities. The distinction matters in extending
symmetry arguments from real secular equations to Jordan blocks
\cite{BenderMannheim}.

For $\EE$ we also require the coefficient of the antilinear map
to be real in the given coordinates. Requiring its square to be
the identity gives the parity convention of \cite[Sec.~II]{Deng}.
The fixed-involution block description and its phase change to
a real matrix are special cases of Trench's conjugate matrix
relations \cite[Theorem~6.1]{TrenchConjugate}. For the support
graph criterion in \cref{thm:bipartite}, the period-two step
also occurs in the theory of cyclic matrices
\cite[Theorem~4.1]{TamCyclic}. A commuting antiunitary involution
always gives an orthonormal real basis, but it need not have a
real coefficient in the prescribed basis. The fixed-vector
construction in \cref{sec:contribution-IkramovReal} makes this
distinction explicit.

\subsection{Unitary similarity to the adjoint}
\label{sec:local-RW}
Radjavi and Williams \cite[Theorem~3]{RadjaviWilliams} characterize
unitary equivalence to the adjoint by a factorization $A=MF$
where $M$ is a Hermitian involution and $F$ is Hermitian. This
is exactly $\mathcal J$. Their square-root argument in
\cref{prop:unitary-adjoint-J} exploits $[A,U^2]=0$ for a unitary
adjoint witness $U$. With $V$ a unitary square root obtained by
interpolation in $U^2$, $M=V^{-1}U$ is a unitary involution
and $F=MA$ is Hermitian. On spaces with form $[x,y]=(Ux,y)$,
the same commutation relation appears in
\cite[preprint, Propositions~3.3 and~3.6]{PST}. A real orthogonal
witness creates the further question of whether the normalization
can be made real. The answer depends on the symmetry of the witness
as explained in \cref{prop:intertwiner-asymmetry}.

A matrix in \cite[p.~179]{RadjaviWilliams} illustrates how
the orthonormality requirement changes the answer. Take
\begin{equation}
 \begin{gathered}
 T_1=\begin{pmatrix}
 0&0&1&\mathrm{i}\\0&1&1&1\\-1&-1&2&0\\\mathrm{i}&-1&0&3
 \end{pmatrix},\qquad \mathcal{P}=\diag(1,1,-1,-1),\\
 T_1^\dagger \mathcal{P}=\mathcal{P}T_1.
 \end{gathered}
\end{equation}
Thus $T_1\in\mathcal J$ and admits a real representation.
Its Hermitian part is $\diag(0,1,2,3)$. A commuting antiunitary
would preserve this simple Hermitian part and hence have the
form $DK$ with $D$ diagonal unitary. The real entries in
positions $13,23,24$ force all four phases equal, whereas
the imaginary entry in position $14$ forces opposite phases.
Thus $T_1\notin\UA$.

The metric formulations in
\cite{WangChiaZhang,WangIJTP,WangRSTA} help distinguish
two operations often denoted by time reversal. Taking the
adjoint of a matrix reverses product order. Conjugation by
an antilinear operator on states preserves product order.
Consequently, for $n>1$ no fixed antilinear involution on
states can act as the adjoint on all matrices.

For a given matrix the existence of an invertible commuting
antilinear map is nevertheless equivalent to the existence of a
nonsingular Hermitian metric for pseudo-Hermiticity
(\cref{thm:pseudo}). Requiring a real involutory parity is more
restrictive than requiring a unitary adjoint witness in size two.
Indeed, \cref{main:order} and \eqref{eq:app-corrected-two} give
\[
 \PP\subsetneq\mathcal J=\GG=\CC=\UA=\US\qquad(n=2).
\]
All six classes have maximal real dimension six. The matrix
in \eqref{eq:app-direct-counterexample} exhibits the strict
inclusion, and \cref{sec:support-two} constructs the unitary
witnesses in Schur coordinates.

\subsection{Realification by unitary similarity}
\label{sec:contribution-IkramovReal}
Ikramov \cite[Theorem~1]{IkramovReal} identifies the condition
\begin{equation}
 \begin{aligned}
 A\in\US&\iff A\text{ is unitarily similar to a real matrix}\\
 &\iff \exists U\in U(n):\ AU=UA^*,\quad U^{\mathsf T}=U.
 \end{aligned}
 \label{eq:Ikramov-realification}
\end{equation}
Indeed the Takagi factorization $U=VV^{\mathsf T}$ gives
$R=V^\dagger AV=R^*$. Conversely, a real $R$ gives the
witness $VV^{\mathsf T}$. For a symmetric unitary matrix $S$
there is a direct row construction \cite{SergeichukQuiver}.
On complex row vectors the map $C(u)=u^*S$ is antiunitary and
$C^2=I$ since $S^*S=I$ for a symmetric unitary. Every row is
the sum of the fixed row $(u+Cu)/2$ and $\mathrm i$ times the
fixed row $(u-Cu)/(2\mathrm i)$. Inner products on the fixed
space are real, so real Gram--Schmidt yields $n$ orthonormal fixed
rows. Stacking them gives $U^*S=U$ and hence $S=U^{\mathsf T}U$.

More generally, if an antiunitary $L$ commutes with $A$ and
$L^{2k}=I$ for odd $k$, then $C=L^k$ is a commuting antiunitary
involution \cite{BenderBerry,FernandezReal}. For any orthonormal
basis $e_j$ use both lists
\[
 e_j+Ce_j,\qquad \mathrm i(e_j-Ce_j),\qquad j=1,\ldots,n.
\]
Every fixed vector is the real-linear combination given by
expanding $v=(v+Cv)/2$ in that basis. The second list is
essential, since the first vanishes for $C=-K$ in the standard
basis. Discard real dependencies and apply real Gram--Schmidt.
As every vector is the sum of a fixed vector and $\mathrm i$
times a fixed vector, the result is a complex orthonormal basis
in which $A$ is real.

\subsection{The transpose sign and the first obstruction}
\label{sec:contribution-IkramovRecognition}
For a unitarily irreducible $A\in\UA$, write $\Theta=UK$.
Then $\Theta^2=UU^*$ commutes with $A,A^\dagger$, so
$UU^*=\alpha I$. Associativity of $\Theta$ with its square
and antilinearity imply $\alpha\in\R$, and unitarity gives
$\alpha=\pm1$. Equivalently $U^{\mathsf T}=\pm U$.
A negative sign requires even dimension by $\det(UU^*)=1$
\cite[Theorem~3]{IkramovReal}. For any two witnesses $U_1,U_2$,
their quotient $U_2^\dagger U_1$ commutes with
$A^*,A^{\mathsf T}$ and must be scalar. A phase leaves the sign
unchanged. Reducible matrices can admit both signs, as happens
already for $I_2$.

The simultaneous similarity formulation of
\cite[Sec.~3]{IkramovRecognition} gives a short recognition
test in the irreducible case. Solve
\begin{equation}
 \mathcal L(A)=\{Q:\ AQ=QA^*,\quad A^\dagger Q=QA^{\mathsf T}\}.
 \label{eq:Ikramov-linear-test}
\end{equation}
For irreducible $A$, any nonzero $Q\in\mathcal L(A)$ satisfies
$Q^\dagger Q=cI$ with $c>0$ because this nonzero positive
semidefinite matrix commutes with $A^*,A^{\mathsf T}$.
Thus $U=Q/\sqrt c$ is unitary and $\mathcal L(A)$ has
dimension one. If $\mathcal L(A)=0$ then $A\notin\UA$.
For reducible matrices one needs a nonsingular solution.
The polar factor of any such solution still intertwines the
pairs because $Q^\dagger Q$ commutes with the target pair.
\Cref{thm:matched-polar,prop:matched-ascent} also treat the
restricted real and symmetric solution spaces.

\paragraph{A four-dimensional example.}
\label{sec:contribution-IkramovConjugate}
Ikramov \cite[Sec.~3]{IkramovConjugate} separates $\UA$ from $\US$
with the matrix
\begin{equation}
 A_{\mathrm{Ikr}}=
 \begin{pmatrix}
 \mathrm i&1&0&3\\0&2\mathrm i&0&0\\
 0&-3&-\mathrm i&1\\0&0&0&-2\mathrm i
 \end{pmatrix},\qquad
 J_0=\begin{pmatrix}0&I_2\\-I_2&0\end{pmatrix}.
 \label{eq:Ikramov-counterexample}
\end{equation}
Direct multiplication gives $A_{\mathrm{Ikr}}J_0
=J_0A_{\mathrm{Ikr}}^*$ and $J_0J_0^*=-I$, hence membership
in $\UA$. Interchanging basis vectors 2 and 3 gives
\[
 C=\begin{pmatrix}
 \mathrm i&0&1&3\\0&-\mathrm i&-3&1\\
 0&0&2\mathrm i&0\\0&0&0&-2\mathrm i
 \end{pmatrix}.
\]
An eigenbasis is
$z_1=e_1$, $z_2=e_2$, $z_3=(-\mathrm i,\mathrm i,1,0)^{\mathsf T}$,
$z_4=(\mathrm i,\mathrm i,0,1)^{\mathsf T}$, for the four distinct
eigenvalues in that order. Their only orthogonal pairs are
$(z_1,z_2)$ and $(z_3,z_4)$. All four cross inner products
between these pairs are nonzero. Every invariant subspace of a
simple-spectrum matrix is spanned by a subset of its eigenvectors.
Thus there is no partition into two orthogonal complementary
invariant subspaces, and $C$, hence $A_{\mathrm{Ikr}}$, is
unitarily irreducible.

If it were unitarily real, transforming $J_0K$ to a real basis
would produce a nonscalar unitary skew-symmetric matrix commuting
with the real representative. Its orthogonal spectral subspaces
would reduce that representative, a contradiction. Therefore
\begin{equation}
 A_{\mathrm{Ikr}}\in\UA\setminus\US.
\end{equation}
Together with the low-dimensional reduction in
\cref{prop:UA-position}, this proves sharpness at four.
The matrix in \eqref{eq:UA-minus-without-plus} is an alternative
realization of this obstruction.

\subsection{The transpose comparison}
\label{sec:contribution-VermeerOrthogonal}
Every matrix is similar to its transpose. Unitary similarity
to the transpose imposes the additional restriction $\VT$,
and a symmetric unitary transpose witness selects $\VS$
\cite[Theorem~1.2 and Lemma~3.3]{GarciaTener}. For real inputs
Vermeer \cite[Theorems~3 and~8, Corollary~6]{VermeerOrthogonal}
allows real orthogonal implementers, with symmetry preserved
when imposed. Ordinary similarity, unitary similarity and
consimilarity impose different transformation laws
\cite{VermeerConsimilarity}. In particular the fact that every
complex matrix is similar to a complex-symmetric matrix
(\cref{lem:symmetric-similarity}) leaves the test for $\VS$ open.

The small skew-Hamiltonian summands in the transpose decomposition
explain the equality $\VT=\VS$ through size seven
\cite[Corollary~2.3]{GarciaTener}. For the proof in sizes two,
four and six see \cref{lem:small-skew-hamiltonian}.
For sharpness take Vermeer's real example
\cite[Example~3]{VermeerOrthogonal}, $T=X+Y$, with
$X=\diag(I_2,2I_2,3I_2,4I_2)$ and $Y^{\mathsf T}=-Y$ having
zero diagonal blocks and upper blocks
\[
 Y_{12}=Y_{13}=Y_{14}=Y_{34}=Z_0,\qquad
 Y_{23}=Z_0+W_0,\qquad Y_{24}=2Z_0+W_0,
\]
where $Z_0=\diag(1,-1)$ and
$W_0=\left(\begin{smallmatrix}0&1\\1&0\end{smallmatrix}\right)$.
The equations $[R,X]=0$ and $RY=-YR$ force $R$ to be block
diagonal with $R_2=R_3=R_4=-Z_0R_1Z_0$ from edges $12,13,14$.
Edge $34$ forces $R_3$ to anticommute with $Z_0$, so all four
blocks coincide. Edge $23$ now forces anticommutation with
$W_0$ as well. A real two-by-two matrix anticommuting with both
$Z_0,W_0$ is a multiple of
$J_0=\left(\begin{smallmatrix}0&1\\-1&0\end{smallmatrix}\right)$.
Conversely $I_4\otimes J_0$ satisfies all the equations, including
edge $24$. There is a real orthogonal solution but no real
involutory solution. By the real transpose correspondence
of \cref{prop:Hermitian-transpose-bridge}, $X+\mathrm iY$ is a
Hermitian matrix in $\EE\setminus\PP$. This gives the threshold
in \cref{thm:ER-H-seven-collapse,ex:ER-H-eight} from earlier
transpose results.

\section{From the inclusion order to joint membership}
\label{sec:ch3-priority-2026}
The classical equivalences in
\cref{sec:literature,sec:search-symmetry} explain individual
arrows and several of the small-size coincidences. The question
in \cref{main:order} is whether any further implication holds
among the twenty-one conditions. We keep $K$ and the Euclidean
inner product fixed, allow each condition its own witness and
include reducible and defective matrices. Under these conventions
\cref{thm:hierarchy-complete} proves completeness using sixteen
matrices. For any given size one takes the sublist in
\cref{tab:optimal-sublists} and extends its smaller members by
distinct real scalars outside their spectra.

The construction and the lower bounds answer different questions.
The codes in \cref{tab:optimal-separators} certify every missing
direction of inclusion. The disjoint differences and adjoint
constraints in \cref{thm:optimal-separation} show that no smaller
family can do so, even with arbitrary matrices at the given size.
The same theorem proves that sixteen base matrices are necessary
to cover all sizes under scalar extension. The uniqueness in
\cref{cor:optimal-unique} concerns the choice of an optimal sublist
within this particular collection.

These arguments are independent of the intersection catalogue.
To pass from the order to \cref{main:patterns}, we ask which
conditions can hold together on a single matrix and which can
fail on that same matrix. The conventions on coordinates and
witnesses matter even when two classifications use the same
matrix equations.

\subsection{Symmetry data and matrix classes}
In the scheme of Bernard and LeClair \cite{BernardLeClair} the
positive-sign $Q$ condition with an involutory unitary coefficient
selects $\mathcal J$ in our notation. The positive-metric class
$\QQ$ uses a different restriction. The symmetry classes studied
in \cite{Kawabata,ZhouLee} distinguish point and line gaps and
specify relations between symmetry operations on Hamiltonian families.
For a single matrix, membership in two of our classes requires
each witness separately. Commutation between the two witnesses
is an additional constraint. See \cref{prop:diamond-common-witness}
for a comparison even when the two conditions belong to the same
branch.

The classification of irreducible sectors in
\cite[Secs.~II.C--E]{GarciaGarciaPT} includes the identification
$A\sim\mathrm iA$. Here multiplying a nonzero real scalar by
$\mathrm i$ already changes seventeen answers. A second difference
arises for a prescribed parity. Fixing a real involution of signature
$(p,q)$ and reducing it by real similarity gives the block form
of \eqref{eq:parity-block}. The residual group
$\GL(p,\R)\times\GL(q,\R)$ acts on those four real blocks.
Counting their parameters leaves a separate orbit problem.
If the parity is real orthogonal and $A$ complex symmetric,
the family of \cite{BenderFinite} has the more restricted form
\[
 A=\begin{pmatrix}L&\mathrm i B\\\mathrm i B^{\mathsf T}&R\end{pmatrix},
 \qquad L=L^{\mathsf T}\in M_p(\R),\quad
 R=R^{\mathsf T}\in M_q(\R),\quad B\in M_{p,q}(\R).
\]
This gives $n(n+1)/2$ parameters at fixed parity. Varying parity
adds $pq$. Indeed, choose the real part diagonal with distinct
entries and give the imaginary part connected bipartite support
when $pq>0$. The only compatible parities are the two alternating
signs. The fiber is finite, and this persists on an open set.
For $pq=0$ the parity is scalar and the count is immediate.
The unrestricted count for $\PP$ concerns a different family.

\subsection{Joint obstructions and minimum sizes}
An individual equivalence can settle an intersection. For example,
the Hermitian obstruction in \cref{thm:ER-H-seven-collapse}
follows by transporting a transpose problem to a real matrix.
Likewise the canonical form of a coninvolution under unitary
congruence \cite[Corollary~8.4]{HornSergeichukUnitary} gives
the coefficient step of \cref{lem:unitary-real-parity-form}.
Combined with Ikramov's example this yields the size-four
obstruction in \cref{prop:PT-unitary-square-gap}.

Other comparisons require one matrix with several properties.
For instance, $\UA\setminus\US$ first occurs at four and
$\VT\setminus\VS$ at eight. The two differences first meet at
ten by \cref{thm:gi-uv-full}. The orthogonal restrictions still
leave four possibilities there. The individual thresholds alone
give only the lower bound eight.

For the dimension-six results, the Jordan pairing of
\cite[Theorem~4]{Scolarici} allows a complex coefficient of a
square-$-I$ antilinear map. \Cref{cor:ER-real-collapse} requires
a real involution in the original coordinates. The reduction
through five and the examples of
\cref{prop:ER-six-separations,prop:ER-shared-six-sharp} address
that extra requirement. The adjoint step for the quaternionic
block through size five has a second explanation via the six
trace invariants of \cite[Theorem~3.5]{DjokovicSmith}, detailed
in \cref{sec:quaternion-traces}. The triangular form for real
quaternionic spectra in \cite[Sec.~2]{MerinoSergeichuk} applies
even at multiple eigenvalues. The phase analysis in
\cref{lem:small-quaternion-real-spectrum} uses the additional
small-size hypothesis.

For $\UA\setminus\US$ with real spectrum, the coefficient
correspondence \eqref{eq:coefficient-transfer} relates the
diagonalizable case to the transpose obstruction. The proofs in
\cref{prop:real-spectrum-unitary-square-gap,thm:adjoint-antiunitary-eight}
also address defective examples and the three adjoint conditions.
The distinction between degeneracies forced at all eigenvalues
and those forced only at real eigenvalues is proved by the
kernel calculations in \cref{sec:support-chains}.

\subsection{Intersections, exclusions and limits}
The general rank-pencil criterion in
\cite[Theorem~1.1 and Proposition~4.1]{DerksenKlepMakamVolcic}
provides simultaneous similarity tests after adjoining matching
adjoint or transpose letters. Its bound on matrix size still
quantifies over coefficient tuples. The matched equations
of \cref{thm:matched-polar} and the improving minor in
\cref{prop:matched-ascent} give a direct construction of
witnesses for the indicated solution spaces. The rank step
uses \cite[Lemma~2.2]{IvanyosKarpinskiSaxena} and the greedy
method for spaces of homomorphisms \cite{IvanyosWong}.
These procedures decide given inputs. Realizability of a
simultaneous pattern requires the additional exclusions and
constructions in \cref{chap:intersections}.

For the positive intersections, closing a selection means
adjoining every condition it implies, as in formal concept
analysis \cite{GanterRudolphStumme}. The number of closed
selections arising from nonempty requirements is $586$ from
size eight by \cref{thm:positive-586}. Prescribing failures as
well as successes distinguishes $575$ exact positions in $\GG$
and $12$ outside it. All $587$ first coexist at sixteen by
\cref{thm:final-minima,cor:full-all-sizes}.

\paragraph{Limits of matrices.}
\label{sec:closure-literature}
Euclidean closure instead asks which matrices can be approached
at fixed size. The cycle criterion of
\cite[Corollary~4.20]{EngelSchneider} applies within each strongly
connected support component of a limit in $\overline{\QD}$.
Compare the block criterion in \cite[Theorem~6.12(v)]{HMSDiagonal}.
The metric rescaling in \eqref{eq:closure-diag-path} permits
one-way entries between different components. For real involutions
the block forms of \cite{TrenchConjugate,Deng} describe each
fixed witness. The paired flag of \cref{thm:closure-flag}
records what survives as their norms diverge. With both square
signs present the corresponding subspaces can approach each
other. \Cref{ex:closure-obstruction,ex:closure-mixed-limit}
show why a direct substitution of an arbitrary mixed central
block fails.

Basu and Roy \cite{BasuRoySelection} bound the complexity of
semialgebraic paths approaching a point of the closure.
In \cref{lem:closure-arc} the quantity bounded is the degree of
a polynomial vector in a homogeneous quotient description.
These measures depend on the representation of the path.
For the semialgebraic dimensions in \cref{prop:closure-dimensions}
see \cite[Proposition~3.16 and Theorem~3.18]{CosteSAG}.
The matching lower bounds rely on examples in the sets of
points actually added by closure. The example in
\cref{sec:classification-geometry-link} illustrates a further question. Limits
from a prescribed exact region must respect all the tests and
exclusions along one approximating sequence.

\section{Trace tests for simultaneous unitary and orthogonal similarity}
\label{sec:search-trace}
Specht's theorem \cite{Specht1940} compares a matrix and its
adjoint with a second such pair. Pearcy
\cite[Theorem~1]{Pearcy} gives a finite bound $2n^2$.
Procesi's trace generators \cite[Theorem~7.1]{Procesi}
apply to orthogonal invariants of matrix tuples. To use trace
words as orbit tests one must specify how adjunction acts on
the two lists of letters. This matters for the real-orthogonal
and unitary tests in \cref{prop:new-word-tests}.

\begin{proposition}[Trace words with matched letters]
\label{prop:public-matched-letters}
Two complex tuples $A=(A_j)_{j=1}^r$ and $B=(B_j)_{j=1}^r$
of square matrices of order $n$ are simultaneously unitarily
similar if and only if
\begin{equation}
 \tr w(A_1,\ldots,A_r,A_1^\dagger,\ldots,A_r^\dagger)
 =\tr w(B_1,\ldots,B_r,B_1^\dagger,\ldots,B_r^\dagger)
 \label{eq:review-Jing-starwords}
\end{equation}
for every word with the same indexed adjoint letters on both
sides. For real tuples the analogous condition with transposes
characterizes simultaneous real orthogonal similarity. In both
cases it suffices to test lengths through $2n^2-1$.
\end{proposition}
\begin{proof}
Necessity follows by conjugating each word. Conversely,
extend the equality linearly to noncommutative
polynomials. If $f(A,A^\dagger)=0$, then
\begin{equation}
 0=\tr(f(A)^\dagger f(A))=\tr(f(B)^\dagger f(B)),
\end{equation}
so $f(B)=0$ by positivity of the Frobenius norm. The reverse implication
holds too. Evaluation therefore defines a trace-preserving $*$-isomorphism
between the generated finite-dimensional matrix $*$-algebras. Such an
algebra is a direct sum of full matrix algebras, acting with multiplicities.
The trace of each minimal projection records its multiplicity. Preservation
of those traces makes the two representations unitarily equivalent.
The resulting unitary implements the simultaneous similarity.

For real tuples, replace adjoint letters by matched transpose letters.
The complex theorem first gives an invertible unitary intertwiner
$U=P+\mathrm{i}Q$, with real $P,Q$. Both $P$ and $Q$ intertwine the real tuples.
Both $P$ and $Q$ can be singular, as $U=\diag(1,\mathrm i)$
shows. Nevertheless
$\det(P+tQ)$ is a nonzero polynomial, since it is nonzero at $t=\mathrm{i}$.
Thus some real $t$ makes $W=P+tQ$ invertible. Matching transpose
intertwinings imply that $WW^{\mathsf{T}}$ commutes with every $A_j$.
Consequently
\begin{equation}
 O=(WW^{\mathsf{T}})^{-1/2}W
\end{equation}
is a real orthogonal intertwiner.

Finally consider the span of the paired block diagonal words
$\diag(w(A,A^\dagger),w(B,B^\dagger))$, including the identity.
At length zero this span has dimension one. Any equality of
successive spans gives stabilization under multiplication by
every letter. The dimension bound $2n^2$ therefore gives
stabilization by length $2n^2-1$. The trace difference is a
linear functional, so agreement through that length suffices
\cite[Theorems~3.1--3.2]{GroheRattanSeppelt}.
\end{proof}

\paragraph{Why indexing matters.}
For a comparison with span-closure conditions
\cite{Jing}, consider the matrix units
\begin{equation}
 (A_1,A_2)=(E_{12},E_{21}),\qquad
 (B_1,B_2)=(2E_{12},\tfrac12 E_{21}).
\end{equation}
Both spans are closed under transpose and adjoint. With $R=\diag(1,2)$,
$B_j=R^{-1}A_jR$, so
\begin{equation}
 \tr w(A_1,A_2)=\tr w(B_1,B_2)
 \quad\text{for every ordinary word }w.
\end{equation}
But $\|A_1\|_{\mathrm F}^2=1$ and $\|B_1\|_{\mathrm F}^2=4$, ruling out simultaneous
unitary or real orthogonal similarity. Here $A_1^\dagger=A_2$
whereas $B_1^\dagger=4B_2$. The indexed coefficients matter even
when each span is invariant under adjunction.

Over $\C$, replacing adjoints by transposes loses positivity.
For example,
\begin{equation}
 N=\begin{pmatrix}\mathrm{i}&1\\1&-\mathrm{i}\end{pmatrix},\qquad N^{\mathsf{T}}=N,\quad N^2=0,\quad N\ne0
\end{equation}
has the same power traces as zero. Even for rectangular
inputs the rows $(1,\mathrm i)$ and $(0,0)$ have identical
bilinear row Gram matrices and different ranks.
For rectangular families and the positive inner product, the
indexed products $A_iA_j^\dagger$ and $B_iB_j^\dagger$ are
closed under the same adjoint rule $ij\mapsto ji$. Thus their
ordinary trace words determine the existence of a common left unitary by
\cref{prop:public-matched-letters}. After applying it, vertical
stacking gives two matrices with identical row Gram matrices.
The isometry between their row spaces extends to a unitary on
the full space, yielding a common right unitary even at deficient
rank. The real proof replaces the two unitaries by orthogonal
matrices.

\section{How long must the trace words be?}
\label{sec:odd-priority}
The common bound in \cref{prop:public-matched-letters} treats
arbitrary matched tuples. Fixing the relation between the tuples
can lower the optimum. \Cref{chap:trace-lengths} treats three
comparisons. Here we identify their distinct hypotheses and
relate the bounds to earlier results.

\subsection{The sign test and real transpose equivalence}
For the pair $(X,Y)$ and its sign change $(X,-Y)$, traces of
even words agree automatically. Equality of odd traces is their
vanishing. The real tuple criterion in
\cite[Theorems~3.1--3.2]{GroheRattanSeppelt} therefore gives a
finite test. For real symmetric $X$ with simple spectrum the orthogonal
intertwiner is a parity. The question in \cref{sec:odd-exact}
is the \emph{least} uniform length for this particular comparison,
counting every occurrence of $X$ as well as the other letters.

In the skew case this has an equivalent formulation. Given real
$T$, put $X=(T+T^{\mathsf T})/2$, $Y=(T-T^{\mathsf T})/2$.
Exchanging $T$ and $T^{\mathsf T}$ fixes $X$ and negates $Y$.
Both substitutions are linear and invertible on the two letters.
Consequently, for each $L$ the equalities
\[
 \tr w(T,T^{\mathsf T})=\tr w(T^{\mathsf T},T)
 \qquad (|w|\leq L)
\]
are exactly the odd-word conditions through $L$ for $X,Y$.
An orthogonal similarity taking $T$ to $T^{\mathsf T}$ preserves
$X$ and negates $Y$, by transposing the similarity. Conversely,
an orthogonal parity implements that similarity. Compare
\cite[Lemmas~9--10 and Theorem~11(2)]{VermeerOrthogonal}.
For $n\geq3$ and simple symmetric part the sharp uniform length
for this transpose comparison is therefore $L_{\rm odd}(n)$.
The upper bound follows by restriction, and the skew examples
attain both lower bounds.

The low-dimensional criteria in
\cite[Eqs.~(9)--(11)]{DelAguilaSaavedra} and
\cite[Eq.~(3) and Theorem~1]{GarciaPooreTener} concern imaginary
parts of trace products and complex-symmetric representatives.
For generators of the orthogonal invariants in sizes three and five
see \cite[Theorems~2.2 and~4.2]{DjokovicOrthogonalSmall}.
At size three the listed generators have degree at most six. The length $2n-2$ in
\cite[Theorem~2.4, p.~239]{GutermanPaz} bounds the word length needed
to span the full matrix algebra in the presence of a nonderogatory
generator. Spanning that algebra and separating two prescribed
tuples by traces are different tasks.

The skew witnesses also give lower bounds for unitary similarity
tests on real inputs. For arbitrary complex inputs, the rank-two
construction of \cref{thm:specht-exact} gives $3d-3$.
The optimal sign test for simple symmetric $X$ has a different
dependence on size. By \cref{thm:odd-exact}, for $n\geq3$ its
length is $2n$ if $n-1$ is a power of two and $2n+1$ otherwise.

\paragraph{From cycles to the uniform bound.}
The isometry in \cite[Proposition~3.3]{HammackImrichKlavzar}
supplies the distance information in \cref{lem:odd-long-cycle}.
The choice to interpolate at position three last lets the
remaining candidate sets fit within the length $2n$.
For \cref{lem:odd-grid} set $D=2n+\eta-L$. The array of
cyclic products is orthogonal on the $h$-fold grid to all
monomials through total degree $D$. For $0\leq D<h(n-1)$
the duality formula in \cite[Corollary~5.12]{CampsMorenoDuals}
with $k=D+1$ gives the complementary degree $h(n-1)-D-1$.
The derivative weights appear explicitly over finite fields in
\cite[Theorem~5.7]{BeelenDatta}. If $D\geq h(n-1)$, ordinary
grid interpolation already forces the array to be zero.
At $h=L=3$ the zero diagonal gives three further linear factors.
The sign under transposition determines the symmetry of the
quotient. The positive row argument in
\cref{lem:odd-row,lem:odd-mixed} then excludes every triangle
using a symmetric edge. For a surviving skew triangle it forces
the degree equalities in \cref{prop:odd-uniform}. These are the
steps leading to $2n+1$ for arbitrary real $Y$.

\paragraph{Support components and rank-one blocks.}
The first overlap exponent $q$ excludes an edge of $\Gamma$ from
the union of the earlier moment supports. \Cref{thm:odd-component}
excludes an entire path between the ends of such an edge.
The connected family of rank-one matrices
in \cref{lem:odd-block-types} has a classical irreducibility
test~\cite[Theorem~3.2]{LongstaffRankOne}. Similarly,
\cite[Theorem~3.11(i)]{DmytryshynDopicoVanDooren} supplies the
factorization of an individual rank-one polynomial matrix.
In \cref{lem:odd-block-vector} the shared nodes force the
\emph{same} primitive vector for all pairs of groups. Its degree
$L$ yields $2L$ additional scalar moments.
\Cref{lem:odd-block-weights,lem:odd-block-quotient} use the
weighted values to derive $EH=G^2$, then $E\mid G$ and the
polynomial $Q$ separating the components. This last step forces
the block rank to be one.

\paragraph{A related dimension count.}
Weaver~\cite[Lemma~2.9]{WeaverTuran} applies Tverberg's theorem to
a diagonal operator system. Take the span of $I,X,\ldots,X^{q-1}$,
of dimension $q$ for the simple diagonal $X$ here. At
$n\geq q(b-1)+1$ his construction gives $b$ orthonormal columns
on disjoint supports whose compression of each power is scalar.
Their squared entries give probability measures with matching
moments through order $q-1$.

In \cref{prop:odd-blocks}, the trace conditions force
\emph{equality} in this count. Indeed, the weighted Lagrange
identity applied to $1,Q,\ldots,Q^{b-1}$ forces $n-1\leq q(b-1)$.
The common divided-difference polynomial of degree $q-1$ contains
coprime factors of combined degree $bq-n$, giving the reverse
inequality. Invertibility of the compressed skew matrix forces
$b$ even. The combination of these conclusions with complete
multipartite support is the structural reason that $2n$ suffices
precisely in the exceptional dimensions.

\paragraph{Where the examples enter.}
The odd-cycle lower bound uses the phase construction of
\cite[Supplement, Proposition~7]{WangGuoImaginarity}. In odd
dimension the phase of a purely imaginary cycle product can be
matched by purely imaginary edges, after diagonal changes of
phase. In even length such a product of edge weights would be
real. The construction in \cref{prop:odd-even-example} instead
forces at least $2N-2$ copies of the first letter for every
nonzero odd trace in even dimension $N$.

The four-dimensional pair in
\cite[Supplement, Eqs.~(44)--(45)]{WangGuoImaginarity}
already provides an input for the lift. Dividing its second
letter by $\mathrm i$ gives $J^2=-3I$. With at most five copies
of $X$, cancel cyclically adjacent $J$'s. One surviving $J$ gives
zero. Three require three distinct positive gaps by alternation,
hence at least six copies of $X$. Five require all gaps one, and
$\tr((XJ)^5)=0$ by transposition and cyclicity. More separated
copies are impossible. A trace with six copies of $X$ and three
copies of $J$ attains length nine. Combining this pair with the
transfer in \cref{prop:odd-lift} gives the progression $n=3q+1$
with first length $6q+3$.

Geronimo and Van Assche~\cite[Sec.~II]{GeronimoVanAssche}
use equal inverse-branch weights with the choice $W=T'/q$.
Totik~\cite[Sec.~5, Eq.~(10)]{TotikInverse} explicitly bounds the
degree of the branch sum. The Newton calculation in
\cref{prop:odd-lift} verifies this scalar statement directly.
The matrix argument compresses \emph{each} cyclic gap, counts
the distinct nodes at the two endpoint levels and transfers a
nonzero trace at equality. This yields the sharp dimension
$n=q(N-1)+1$ from every even $N\geq4$.

\subsection{Simultaneous realification of Hermitian matrices}
Wang and Guo~\cite[Tables~I--II, Theorem~3 and Proposition~2]{WangGuoImaginarity}
give the nondegenerate lengths six and nine in dimensions three
and four and the bounds $2d$ and $d^2$ in general for $d\geq3$.
Their supplementary Lemma~13 characterizes realifiability by
labelled cycles. In \cref{thm:wg-bounds}, interpolation isolates
a shortest nonreal product at a cost of at most $3d-3$ letters.
The cyclic proof needs only a single simple eigenvalue to remove
a realifiable summand. Both proofs apply to any number of letters
when the real span contains a matrix with simple spectrum.

The matching lower bound uses two Hermitian letters $H,WW^\dagger$.
The signed interpolation weights in \eqref{eq:wg-rows} cancel
the traceless parts of $W^\dagger H^a W$ for $a<d-3$. The next
three moments have independent traceless parts. Three distinct
gaps are necessary, and \eqref{eq:wg-sharp} gives a nonzero
imaginary part at their minimum total cost. This explains why
the parity cutoff and the realification length first differ at
five, where they are ten and twelve, respectively.

Without spectral nondegeneracy, the pair lengths at three and
four and the triple length at three were already known.
For pairs \cref{thm:wg-pairs} gives $12,15,18$ at five, six and
seven. The block reduction for pencils with cubic minimal polynomial
has a precedent in Shapiro \cite{ShapiroCubic}. The two trace
identities in \eqref{eq:wg-two-triangles} also handle cancellation
between blocks.
For triples \cref{thm:wg-triples} gives nine and twelve at four
and five. The proof uses an unsplit two-eigenvalue pencil and
a trace of length at most four on the remaining space.

The \hyperref[sec:wg-intervals]{comparison table} resolves the
finite intervals in Tables~I--II of version~1 for $d\geq3$.
The all-length obstructions in supplementary Propositions~13--15
remain in force outside the unrestricted finite ranges.

\subsection{Specht's criterion for two arbitrary matrices}
\label{sec:specht-priority}
We use the total length in
\eqref{eq:specht-cutoff}. In particular, powers count with their
exponents. Specht's theorem \cite{Specht1940} gives separation
by all words. The optimization in
\cite[Definition~1.1]{SprungTerseness} asks for the smallest
maximum length valid for \emph{every} pair of inputs of a fixed size.
A generating set yields a sufficient cutoff. Minimality as algebra
generators does not imply minimality for separation, since equality
of shorter invariants can determine the value of another invariant
without expressing it polynomially in them.

\paragraph{Size three is classical.}
Pearcy's nine-word test \cite{PearcyThree} was reduced to seven
by Sibirski\u{\i} \cite[Corollary, Eq.~(8)]{SibirskiiThree}.
The largest length is six. Example~3 immediately preceding that
corollary in the Russian original gives the weighted shifts
\[
 A=E_{12}+2E_{23},\qquad B=2E_{12}+E_{23}.
\]
Reversing the basis takes $A^{\mathsf T}$ to $B$. Every binary
word of length at most five contains at most two copies of one
letter and is cyclically equivalent to its reversal. Thus all
shorter Specht traces agree. For $D=xE_{12}+yE_{23}$ one has
$D^2=xyE_{13}$ and $DD^\dagger=\diag(|x|^2,|y|^2,0)$, so
\[
 \tr\bigl(DD^\dagger D^2(D^\dagger)^2\bigr)=|x|^4|y|^2 .
\]
The two values are $4$ and $16$. This proves $\tau(3)=6$ directly
from the earlier work, even though the corollary addresses the
size of a test set. The Hermitian part of $A$ has eigenvalues
$0,\pm\sqrt{5}/2$, so the same example gives sharpness under
the simple-spectrum restriction at three.

\paragraph{Tests from trace algebras in sizes four and five.}
In \cite[Theorems~4.2 and~4.4, Remark~4.3, pp.~660--661]{DjokovicPure}
the test for $4\times4$ matrices consists of twenty words, with
a single word $x^3y^3x^2y^2$ of length ten.
For size five \cite[Theorem~5.1 and proof, pp.~661--663]{DjokovicPure}
gives a sufficient bound of fifteen via homogeneous generators
for two traceless matrices. Indeed, centering $T$ and $T^\dagger$
uses their traces, and expansion of any centered word of degree
$j$ needs traces of length at most $j$. These give upper bounds
of ten and fifteen, respectively. The separate question of
constructing inclusion-minimal test sets appears in
\cite[Problem~8.6, p.~665]{DjokovicPure}.

\emph{A consequence for the twenty-word list.}
The length-ten word can be deleted. To see why the other nineteen
suffice, start from the thirty-two homogeneous trace generators
in \cite[Theorem~4.2]{DjokovicPure} with the substitutions in
Remark~4.3. At $(x,y)=(T,T^\dagger)$ the adjoint reverses a word
and interchanges its letters. This groups twenty-four generator
traces into twelve complex-conjugate pairs, as in the proof of Theorem~4.4,
and preserves degree. Thus the nineteen retained tests determine
all generator traces of degrees through nine. In a polynomial
expression for any word trace of degree $j\leq9$, take the
homogeneous part of degree $j$ by scaling both letters by a
common parameter. No generator of degree ten can occur in it.
Equality of the nineteen tests therefore implies equality of
\emph{all} traces through nine. Now apply \cref{thm:specht-exact}.
The argument gives no minimum cardinality for such a list.

\paragraph{Comparison with algebra length in sizes six and seven.}
Shitov \cite[Corollary~12, p.~461]{ShitovSmall} gives $g=2d-2$ as a
sufficient spanning length for every matrix family in dimension
$d\leq7$, including families generating proper subalgebras.
The standard passage to a separating length $2g+1$ is discussed
before Theorem~B of \cite{SprungTerseness}. For clarity, equip
the two generated unital algebras with the Hilbert--Schmidt inner
product. The Gram matrices of the evaluated words of length at most
$g$ agree by trace equality through $2g$, since the alphabet is
closed under adjoints. Hence the correspondence of evaluated words
extends to an isometry onto the second algebra sending $I$ to $I$.
The matrix elements $\tr(u^\dagger Gv)$ for generators $G$ and
$|u|,|v|\leq g$ agree through length $2g+1$. They force this
isometry to intertwine left multiplication by corresponding
generators. Apply successive multiplications to $I$ and take the
inner product with $I$ to get all trace equalities. Specht's
criterion finishes the argument. This gives $4d-3$, in particular
$21$ and $25$ at six and seven, as deductions from the spanning
bound.

\paragraph{Spectral hypotheses and the repeated-eigenvalue case.}
Bhattacharya and Mukherjea \cite[Theorem~4.1, pp.~100--103]{BhattacharyaUnitary}
use the polar decomposition and consider distinct positive
singular values. A simple Hermitian combination can coexist with
repeated singular values, as for $\diag(1,-1,2)$. The proof of
\cref{cor:specht-simple} uses just one simple eigenvalue to start
each reduction. The degree of its spectral projector plus the
two cyclic word lengths gives \eqref{eq:specht-gram}. The last
undetermined diagonal entry is fixed by a length-one trace.
For the remaining pencils, our argument recovers a simultaneous
unitary orbit from the four traces in \eqref{eq:specht-four}
and lifts it through the singular blocks. It uses no
classification of cubic pencils.

\paragraph{Why one restricted list of traces can miss a distinction.}
Consider the collection of words appearing in
\cite[Eq.~(1), p.~141]{LomidzeDegenerate}. For
$D_\pm=(D\pm D^\dagger)/2$, take the power traces of $D_+$
together with
\[
 \tr(D_+^\ell D_- D_+^m D_-^2),\qquad
 0\leq\ell\leq m\leq n-1.
\]
Even when the Hermitian part is simple, equality of these data
alone does not imply unitary similarity. Indeed, put
\[
 D_t=\diag(1,2)+\mathrm i t(E_{12}+E_{21}),\qquad t=1,2 .
\]
Here $D_+=\diag(1,2)$ is fixed, $D_-$ is off diagonal and
$D_-^2=-t^2I$. Every mixed product in the list is off diagonal
and has zero trace. Yet $\tr(D_tD_t^\dagger)=5+2t^2$ takes
the distinct values $7$ and $13$. The obstruction concerns
the choice of words for unrestricted matrices. It leaves the
Hermitian case separate.

\paragraph{Bounds for the same separation problem.}
For lower bounds, a first nonreal trace of two Hermitian letters
at length $j$ gives a transpose pair first separated at $j$ by
the change of letters in \cref{thm:specht-exact}. This applies
to the witnesses of
\cite[Supplement, Propositions~7--9]{WangGuoImaginarity}.
The first two rows below record deductions from the indicated
sources. They need not be the strongest earlier bounds.
\begin{center}\small
\begin{tabular}{@{}lccccc@{}}
\toprule
Dimension $d$ & $3$ & $4$ & $5$ & $6$ & $7$\\
\midrule
Lower bound from earlier examples & $6$ & $9$ & $10$ & $12$ & $14$\\
Sufficient length from the tests above & $6$ & $10$ & $15$ & $21$ & $25$\\
Exact $\tau(d)$ in \cref{thm:specht-exact} & $6$ & $9$ & $12$ & $15$ & $18$\\
\bottomrule
\end{tabular}
\end{center}
The two-state realification test in \cref{thm:wg-pairs} has the
same finite values through seven. Its upper bound compares a
Hermitian pair only with its conjugate and seeks a common real
basis. Specht's problem allows two arbitrary pairs and asks for a
unitary intertwiner. In particular, the all-length obstruction to
realification from dimension eight onward leaves the finiteness of
$\tau(d)$ intact.

\paragraph{Unrestricted lengths in arbitrary dimension.}
For the same definition of $\tau(d)$,
Sprung \cite[Theorem~B, version~2]{SprungTerseness} obtains
\[
 \tau(d)\leq4d\log_2 d-4d\log_2\log_2 d+10d+1\qquad(d>1).
\]
This follows by bounding the length needed to span a generated
matrix algebra and then passing to traces. Combining the witness
in \eqref{eq:specht-sixteen} with \cref{thm:specht-log} gives
the following interval for unrestricted inputs.
\begin{equation}
 3d-3\leq\tau(d)\leq
 \left\lfloor d\bigl(\log_2d-\log_2\log_2d+C_0\bigr)\right\rfloor,
 \qquad d\geq3,\quad C_0<2.352 .
 \label{eq:specht-review-bounds}
\end{equation}
The right side uses the constant defined in \cref{thm:specht-log}.
The coefficient of $d\log_2 d$ drops from four in the quoted
bound to one here. Our argument exploits Hermitian letters and
matches a single reducing summand before passing to the complement.
It gives no corresponding improvement for the length of an
arbitrary generating set of a matrix algebra.

\emph{Two distinct dimension estimates.}
At a fixed subspace the multiplicities of the compression algebras
satisfy \eqref{eq:specht-area}. The proof uses their commutants
on the successive Gram spaces. An algebra generated by short
compressions can use products of many such compressions.
The degree calculation in \eqref{eq:specht-split} counts those
products for actual spectral projections and still permits
logarithmically many balanced splits. In a different construction,
\cref{prop:specht-weight} uses the determinant of a positive
linear combination to charge each lost kernel direction once.
Its cost \eqref{eq:specht-weight} would yield the conjectured
length under the stated bound on the sum of kernel dimensions.
The multiplicity estimate supplies no such bound at present.

\emph{Finite words and a hypothetical counterexample.}
Khrystik \cite[Theorems~3.3 and~4.2]{KhrystikFinite} describes
finite words with few distinct factors of a given length and
applies factor counts to algebra length. The periodic middle in
\cref{lem:specht-windows} is the direction of Theorem~4.2 needed
here, with an independent proof. Our application starts from the
lexicographically first distinguishing word at the least possible
length. Cyclicity and a triangular minor relate its factors to
ranks bounded in total by $2d^2$. If that length is at least
$3d-2$, \cref{thm:specht-period} forces a middle of period
$3\leq p\leq d$ and length at least $2d-2+p$.
Equality at $k=d$ in the count forces a two-eigenvalue direction
by \cref{prop:specht-border}. These necessary restrictions
leave \eqref{eq:specht-conjecture} open in general. The
hierarchy and the full membership catalogue use only proved
sufficient cutoffs. In particular the open length problem
does not leave any membership pattern undecided.

\section{What the hierarchy determines}
\label{sec:hierarchy-conclusion}
\Cref{main:order} determines every implication between individual
classes. For $n\geq8$ the $28$ arrows of \cref{fig:hierarchy}
generate all $83$ strict inclusions among the twenty-one classes.
Each strict inclusion leaves one false direction and each of the
$127$ incomparable pairs leaves two. Thus $83+2\cdot127=337$
directed inclusions fail. Nine matrices in the construction of
\cref{thm:hierarchy-complete} witness all $337$ failures.
\Cref{thm:optimal-separation} proves that nine is the minimum
from size four, even though the order changes again at eight.
At sizes one, two and three the minima are one, nine and eight,
respectively. A single collection serving every size by scalar
extension needs exactly sixteen base matrices. Within the
collection constructed here, every separating sublist contains
the displayed minimum sublist for its size by \cref{cor:optimal-unique}.

\Cref{main:patterns} determines the effect of imposing several
conditions at once. Nonempty selections give $586$ distinct
intersections from size eight onward. Prescribing failures as
well as successes gives $587$ exact patterns, each with a least
size and a realizing matrix. The first size at which all $587$
occur is sixteen.

For one starting class $X$, the choice of witnesses matters.
Consider $\mathcal J$ at $n\geq4$. Separating it requires four
matrices from our optimal shared sublist, three from the whole
eligible collection and only one chosen freely
(\cref{prop:J-separation-choices}). The first two minima depend
on the displayed collection.

With unrestricted choice, \cref{cor:single-separator} gives a single
matrix in each $X$ having precisely the forced memberships for
$n\geq6$. In smaller sizes two always suffice, and the ten exceptions
show that six is sharp. For $\PP$ the distinction persists for
\emph{every} optimal shared family at $n\geq2$. One matrix suffices
for $\PP$ alone, but requiring a shared family to include such a
matrix raises its minimum from $b(n)$ to $b(n)+1$ by
\cref{cor:PT-separation-cost}.

\paragraph{Reading the hierarchy in physical models.}
In the \hyperref[phys:optical]{waveguides} the same parity survives
a collision and the loss of spectral reality. In the
\hyperref[phys:bosons]{bosonic generator} the energy form explains
why a defect can remain at zero. Closing the
\hyperref[phys:chain]{hopping chain} changes only the spectral
coordinate, while the \hyperref[phys:triangle]{magnetic triangle}
shows how a site basis can obstruct real parity even for a Hermitian
Hamiltonian. The \hyperref[phys:spin]{spin example} loses physical
time reversal while retaining its code.
At each momentum $k$, the \hyperref[sec:chern-insulator]{Chern insulator}
$H_1(k)$ and the trivial insulator $H_3(k)$ have the same five-digit
code. Neither admits a fixed commuting antilinear symmetry. Only
$H_3$ admits a continuous periodic choice
(\cref{prop:family-witnesses}). The hierarchy determines which witnesses
exist at each point. A physical symmetry must also act as prescribed
on the chosen degrees of freedom.

\appendix
\chapter[Trace lengths for three matrix tests]{Trace lengths for parity, simultaneous realification and unitary similarity}
\label{chap:trace-lengths}
A trace test becomes finite once one knows a sufficient word length.
Here we ask for the least length that works uniformly in a fixed
dimension. The three problems differ in the matrices being compared.
The parity test compares a real tuple with its signed version.
For a Hermitian family, the reality of its word traces compares the
family with its entrywise conjugate. In Specht's criterion the two
inputs are arbitrary.

We first prove the exact parity cutoff in \cref{thm:odd-exact}.
\Cref{sec:odd-wg} treats the corresponding lengths in the
simultaneous realification problem of Wang and Guo.
\Cref{sec:specht-exact,sec:specht-general} establish
$\tau(d)=3d-3$ for $3\leq d\leq7$ and the lower bound for all
$d\geq3$. The unrestricted upper bound $3d-3$ in higher dimension
remains conjectural. \Cref{thm:specht-log,thm:specht-period}
give a sufficient length and constrain a possible counterexample.

\section{Parity and the first lower bounds}
\label{sec:trace-parity-start}
Let $X=X^{\mathsf T}\in M_n(\R)$ have simple spectrum and let
$Y\in M_n(\R)$. We seek a real involution $\mathcal P$ commuting
with $X$ and anticommuting with $Y$. In a real orthonormal
eigenbasis of $X$, such an involution is diagonal with signs
$\epsilon_i$. Its defining equations reduce to
$(\epsilon_i+\epsilon_j)Y_{ij}=0$. Thus a nonzero diagonal entry
or an odd cycle in the undirected support of $Y$ precludes parity.
In the absence of both, a two-coloring supplies the signs.

For a word in $X,Y,Y^{\mathsf T}$ count all the letters toward
its length. Call it odd if the total number of $Y$ and
$Y^{\mathsf T}$ letters is odd. A parity also anticommutes with
$Y^{\mathsf T}$, so every odd word has zero trace.
Conversely, a loop or shortest odd cycle yields a nonzero odd
trace by interpolation on the eigenvalues of $X$.
\Cref{thm:finite-odd} gives the elementary upper bound $3n-3$
for $n\geq2$. We begin by testing sharpness in small dimensions.

\subsection{The first four dimensions}
For comparison, Hermitian pairs with obstructions at lengths six
and nine occur in \cite[Supplement, Propositions~7--9]{WangGuoImaginarity}.
\begin{example}[Sharp word lengths in dimensions three and four]
\label{ex:odd-sharp}
Take $X=\diag(1,\ldots,n)$ and $Y=Y_n$ with
\[
 Y_3=\begin{pmatrix}0&1&1\\-1&0&1\\-1&-1&0\end{pmatrix},
 \qquad
 Y_4=\begin{pmatrix}
  0&1&1&1\\-1&0&1&-1\\-1&-1&0&1\\-1&1&-1&0
 \end{pmatrix}.
\]
Both graphs contain a triangle, so parity fails. Since
$Y^{\mathsf T}=-Y$, words reduce up to sign to words in $X,Y$.
One occurrence of $Y$ gives zero trace by its zero diagonal.
With three occurrences, cyclic invariance reduces the trace to
\[
 T(a,b,c)=\tr(X^a Y X^b Y X^c Y)
 =\sum_{i,j,k}x_i^a x_j^b x_k^c Y_{ij}Y_{jk}Y_{ki},
 \qquad a,b,c\geq0 .
\]

In dimension three, transposition and cyclic invariance make
$T$ alternating in $a,b,c$. Length at most five gives
$a+b+c\leq2$, so two exponents coincide. The only remaining
possibility is $\tr(Y^5)=0$ by skew symmetry. But $T(2,1,0)=2$,
so length six is necessary.

In dimension four, $Y^2=-3I_4$. Cancel adjacent $Y$'s, including
cyclically adjacent ones, until a single $Y$ remains or successive
$Y$'s are separated by $X$'s. At length at most eight this leaves
one or three $Y$'s, since five separated occurrences would require
length at least ten. Put $\bm x^a=(x_i^a)_{i=1}^4$ and
$\bm 1=(1,1,1,1)^{\mathsf T}$. For distinct $i,j,k$ and
remaining index $h$, the displayed entries give $Y_{ij}Y_{jk}Y_{ki}$
equal to the sign of the permutation $(h,i,j,k)$. Consequently
\[
 T(a,b,c)=\det[\,\bm 1,\bm x^a,\bm x^b,\bm x^c\,] .
\]
A nonzero determinant requires three distinct positive exponents,
so $a+b+c\geq6$. At length nine, $T(3,2,1)=-12$.
This proves sharpness for both sizes.

For $n=1$ the single trace $\tr Y$ suffices. For $n=2$ the loop
argument gives the sharper cutoff two, since a loop-free graph
on two vertices is bipartite. The example $X=\diag(1,2)$,
$Y=\diag(1,-1)$ has $\tr Y=0$ and $\tr(XY)=-1$, proving optimality
at two. The estimate for larger sizes is refined below.
\end{example}

\subsection{How long must the odd words be?}
Let $L_{\rm odd}(n)$ be the least uniform cutoff in
\cref{thm:finite-odd} for a real symmetric $X$ with simple spectrum
and arbitrary real $Y$. By \cref{ex:odd-sharp}, the first four
values are $1,2,6,9$. For larger sizes the following cycle
construction supplies the lower bound that will be sharp when
$n-1$ is a power of two. We compare it first with the elementary
estimate in \cref{thm:finite-odd}.
\begin{equation}
 \begin{cases}
  2n,&n\geq3\ \text{odd},\\
  2n-2,&n\geq4\ \text{even}
 \end{cases}
 \ \leq\ L_{\rm odd}(n)\ \leq\ 3n-3 .
 \label{eq:odd-length-bounds}
\end{equation}
We adapt the cycle in \cite[Supplement, Proposition~7]{WangGuoImaginarity} to real skew-symmetric $Y$. The lower bound uses this special case. The upper bound in \cref{thm:finite-odd} allows nonskew $Y$.

\paragraph{Relation to Hermitian pairs.}
For $Y^{\mathsf T}=-Y$ put $B=\mathrm iY$. Then $X,B$ are
Hermitian. A word with $k$ letters $Y$ acquires the factor
$\mathrm i^k$ on replacing $Y$ by $B$. Since the original trace
is real, reality of all the new traces is equivalent to vanishing
of the old odd traces, at each cutoff. Transposed letters change
only the overall sign. In a real orthonormal eigenbasis of $X$ a
commuting antiunitary for $X,B$ has a diagonal unitary coefficient.
Its phases must be opposite across each edge of $Y$. Dividing
them by the phase at one vertex in each component gives a sign
assignment, hence a real parity. Conversely a sign assignment
gives a commuting antiunitary involution for $X,B$.

Related low-order tests occur in the CP invariants of
\cite[Eqs.~(9)--(11) and Appendix~A]{DelAguilaSaavedra} and in
the complex-symmetric representative tests of
\cite[Eq.~(3) and Theorem~1]{GarciaPooreTener}.
Wang and Guo \cite[Supplement, Propositions~8--9]{WangGuoImaginarity}
obtain optimal lengths six and nine for pairs of density matrices
in sizes three and four. Real affine shifts and nonzero real
rescalings of the two Hermitian letters preserve the test at every
cutoff by expansion in both directions. For instance, dividing
their second matrix in Eq.~(44) by $\mathrm i$ gives a real skew
matrix with $Y^2=-3I$. Before the affine normalization in
Eq.~(45), their trace is $-64\mathrm i$. Dividing by
$\mathrm i^3$ for the three occurrences of the second letter gives
$\tr(X^3YX^2YXY)=64$, compared with $-12$ in \cref{ex:odd-sharp}.
Both examples exclude every cutoff below nine.

\begin{proof}[Proof of the lower bounds in \eqref{eq:odd-length-bounds}]
For odd $n\geq3$ take indices modulo $n$ and put
\[
 x_j(\phi)=\cos(\phi+2\pi j/n),\qquad
 X(\phi)=\diag(x_0,\ldots,x_{n-1}),\qquad
 Y_{j,j+1}=1,\quad Y_{j+1,j}=-1,
\]
with all remaining entries of $Y$ zero.
At $\phi=\pi/(2n)$ the $x_j$ are distinct. Indeed, equality of
two cosines requires equal angles modulo $2\pi$ or a sum divisible
by $2\pi$. The former identifies the indices and the latter would
require $1+2(j+k)$ to be divisible by $2n$.
The support is an odd cycle, so \cref{thm:bipartite} excludes parity.

Consider a word of length less than $2n$ with an odd number of
$Y$ letters, removing transposes up to sign. With fewer than $n$
such letters the trace vanishes because the cycle has no shorter
odd closed walk. Otherwise there are fewer than $n$ copies of $X$.
The trace as a function of $\phi$ is then a trigonometric polynomial
of degree less than $n$. Cyclic relabeling makes it $2\pi/n$-periodic,
so only its constant Fourier coefficient can survive.
Reflection $j\mapsto-j$ replaces $X(\phi)$ by $X(-\phi)$ and
$Y$ by $-Y$. Hence the constant equals its negative and is zero.

At length $2n$, a closed walk with $n$ steps on this odd cycle
must go all the way around in one of its two orientations. Thus
\begin{align*}
 \tr(X^{n-1}YXY^{n-1})
 &=\sum_j x_j^{n-1}(x_{j+1}-x_{j-1})\\
 &=\frac{2\sin(2\pi/n)}{n}\frac{\mathrm{d}}{\mathrm{d}\phi}\sum_j x_j^n\\
 &=-n\,2^{2-n}\sin(2\pi/n)\sin(n\phi).
\end{align*}
For the last equality expand each cosine into exponentials.
The sum over $j$ retains only frequencies divisible by $n$,
which for the odd power $n$ are $\pm n$. Hence
$\sum_j x_j^n=n2^{1-n}\cos(n\phi)$. The trace is nonzero at
$\phi=\pi/(2n)$. For even $n\geq4$ extend the odd example of
size $n-1$ by a fresh real diagonal entry of $X$ and a zero
summand of $Y$. Every odd trace is unchanged and the odd cycle
remains. This gives $2n-2$. At four the sharper example above
gives nine.
\end{proof}

\section{The optimal length of the odd-word test}
\label{sec:odd-exact}

An odd word contains an odd total number of copies of $Y$ and
$Y^{\mathsf T}$. Its length counts \emph{all} letters, including
every copy of $X$. A loop can be detected in at most $n$ letters.
The uniform cutoff $L_{\rm odd}(n)$ must also detect pairs for which many contributions to each trace cancel.

The two arithmetic cases arise from a divisibility constraint on the
connected components studied below. For the first lower bounds see
\eqref{eq:odd-length-bounds} and
\cite[Supplement, Propositions~7--9]{WangGuoImaginarity}.
\Cref{sec:odd-priority} discusses the relation to earlier work.
\begin{theorem}[Optimal odd-word cutoff]\label{thm:odd-exact}
Let $X=X^{\mathsf T}\in M_n(\R)$ have simple spectrum and let
$Y\in M_n(\R)$. Then $X+\mathrm iY\in\PP$ if and only if
\eqref{eq:finite-odd} holds for all odd words of length at most
$L_{\rm odd}(n)$, where the least possible uniform cutoff is
\begin{equation}
 \boxed{\displaystyle
 L_{\rm odd}(n)=
 \begin{cases}
 n, & n=1,2,\\
 2n, & n\geq3\ \text{and } n-1\text{ is a power of two},\\
 2n+1, & n\geq3\ \text{and } n-1\text{ has an odd divisor greater than one}.
 \end{cases}}
 \label{eq:odd-exact}
\end{equation}
Both lower bounds for $n\geq3$ are attained with skew-symmetric $Y$.
\end{theorem}

The general upper bound $2n+1$ has one letter to spare precisely
at $n=3,5,9,17,33,\ldots$ among the sizes $n\geq3$. The decisive restriction
concerns the number of groups into which a surviving skew triangle
forces the eigenvalues of $X$ to split.

\paragraph{Proof strategy.}
\Cref{prop:odd-uniform} gives the upper bound $2n+1$. The rest of
the proof asks when the last letter is necessary. If parity fails
despite vanishing through $2n$ in size $n\geq5$, \cref{thm:odd-component,prop:odd-blocks} force
$n-1=q(b-1)$ with $b\geq4$ even. Conversely,
\cref{prop:odd-even-example,prop:odd-lift} start at even size $b$
and realize every dimension $q(b-1)+1$. At size seven
\cref{fig:odd-support} compares the skew support graph with
the graph of the early moments. \Cref{ex:odd-seven} gives
the corresponding trace calculation. After the
\hyperref[sec:odd-attainment]{conclusion of the proof},
\cref{thm:odd-sharper} supplies an independent check at size five.
For Wang and Guo's simultaneous realification problem, a rank-two
construction gives the exact length under spectral nondegeneracy
in \cref{thm:wg-bounds}. The same length holds for unrestricted
pairs through size seven and triples through size five by
\cref{thm:wg-pairs,thm:wg-triples}. Finally,
\cref{thm:specht-exact,cor:specht-simple} use the same witnesses
and a comparison of two cyclic subspaces to obtain sharp lengths
for unitary similarity under the stated hypotheses. We then state
the general conjecture \eqref{eq:specht-conjecture}, prove the
unrestricted bound \eqref{eq:specht-log} and derive a necessary
condition for a later first discrepancy in \cref{thm:specht-period}.

\subsection{Detecting longer odd cycles}

Work in an orthonormal eigenbasis of $X$, with
$X=\diag(x_1,\ldots,x_n)$. The traces $\tr(X^aY)$ for $0\leq a<n$
determine the diagonal of $Y$ by Vandermonde inversion. We may
therefore assume it vanishes. Write $\Gamma_Y$ for the undirected
support graph in \cref{thm:bipartite}. In the five-cycle of
\cref{fig:odd-support}(a), alternating the signs along the first
four edges forces the two ends of the closing edge to have the
same sign. The next lemma bounds the length needed to detect
such an obstruction by a trace.

\begin{lemma}\label{lem:odd-long-cycle}
If the shortest odd cycle in $\Gamma_Y$ has length $g\geq5$, some
odd word of length at most $2n$ has nonzero trace.
\end{lemma}
\begin{proof}
Fix a shortest odd cycle $v_1,\ldots,v_g,v_1$. As in the proof of
\cref{thm:finite-odd}, every closed walk of length $g$ is a simple
cycle, and distances between its vertices agree with the shorter
arc lengths. This is the isometry property of a shortest odd cycle
\cite[Proposition~3.3]{HammackImrichKlavzar}. In particular such a
cycle has no chord. To keep the total length within $2n$ we choose
the order of interpolation below. Write $N(v)$
for the neighbors in $\Gamma_Y$ and take indices modulo $g$. Put
\[
 A_j=N(v_{j-1})\cap N(v_{j+1}).
\]
Rotate the indexing so that $|A_1|\geq |A_g|$, for instance by
maximizing $|A_1|$. Select the positions of the cycle in the order
\[
                        1,\ 2,\ 4,\ 5,\ \ldots,\ g,\ 3 .
\]
At each step let $S_j$ be the possible vertices at position $j$
among ordered $g$-cycles agreeing with the target at the positions
already selected. This order leaves the choice of position $3$
until both $v_2$ and $v_g$ are fixed.

The sets $S_2,\ldots,S_{g-1}$ are pairwise disjoint. Indeed
$S_2\subseteq N(v_1)$, whereas the other positions have distance
at least two from $v_1$ and distinct pairs of distances from
$v_1,v_2$. Their union misses $A_1$. It misses $v_1$ by simplicity.
Every other $w\in A_1$ has distance pair $(2,1)$ since a triangle
is impossible. Only position $3$ has this pair. By that step $v_g$
is fixed, and $wv_g$ would be a chord. Also $S_g\subseteq A_g$
since positions $g-1$ and $1$ have already been selected. Hence
\[
              \sum_{j=1}^g |S_j|
               \leq n+(n-|A_1|)+|A_g|\leq2n .
\]
For each $j$ take $f_j$ of degree $|S_j|-1$ equal to one at $x_{v_j}$
and zero at the other nodes of $S_j$. Choose $Z_j\in\{Y,Y^{\mathsf T}\}$
with $(Z_j)_{v_jv_{j+1}}\ne0$. In the expansion of
$\tr(f_1(X)Z_1\cdots f_g(X)Z_g)$, applying the constraints in
the selection order leaves exactly the target product. The product is
nonzero. Expanding the polynomials uses odd words
of length at most $g+\sum_j\deg f_j=\sum_j|S_j|\leq2n$.
\end{proof}

\subsection{One interpolation argument for products of entries}

From now on suppose $n\geq5$ and all odd traces through length $2n$
vanish. Put
\[
 S_0=\tfrac12(Y+Y^{\mathsf T}),\qquad C=\tfrac12(Y-Y^{\mathsf T}),
 \qquad P(t)=\prod_{i=1}^n(t-x_i),\qquad p_i=P'(x_i).
\]
The matrices $S_0,C$ have zero diagonal. By multilinearity we may use
$S_0,C$ as letters in place of $Y,Y^{\mathsf T}$, counting either as
one occurrence. We interpolate on the grid of nodes $x_i$, using
the unique polynomial of degree less than $n$ in each variable.
An unqualified degree is a total degree.

The scalar estimate below is the duality formula for polynomial
evaluation on a Cartesian grid. For the derivative weights over
a finite field see \cite[Theorem~5.7]{BeelenDatta}, and for the
arbitrary-field version see \cite[Corollary~5.12]{CampsMorenoDuals}.
We give a direct coefficient proof over $\R$ so that the effect of
the word length and the additional triangle factors is explicit.

\begin{lemma}[Grid interpolation]\label{lem:odd-grid}
Suppose the odd traces vanish through $2n+\eta$, where $\eta=0$ or $1$.
For words $U,V$ of combined length $L$ with an odd combined number
of letters from $\{S_0,C\}$, the interpolant of
$p_i p_j U_{ij}V_{ji}$ has degree at most $L-3-\eta$.
For $D,Z\in\{S_0,C\}$ put $T_{ijk}=D_{ij}Z_{jk}Z_{ki}$. Then
\begin{equation}
 \begin{aligned}
 p_i p_j p_k T_{ijk}
   &=\Delta(x_i,x_j,x_k)F(x_i,x_j,x_k),\\
 \Delta(s,t,z)&=(t-s)(z-s)(z-t),\qquad \deg F\leq n-4-\eta .
 \end{aligned}
 \label{eq:odd-grid-triangle}
\end{equation}
The polynomial $F$ is alternating in $s,t$ for $D=S_0$ and symmetric
in $s,t$ for $D=C$. It is fully symmetric when $D=Z=C$.
\end{lemma}
\begin{proof}
For $h=2,3$ let $U_1,\ldots,U_h$ have total length $L$ and odd
combined count. Write $i_{h+1}=i_1$. The interpolant of the cyclic
product weighted by $\prod_j p_{i_j}$ is
\[
 \sum_{i_1,\ldots,i_h}
    \prod_{j=1}^h \left((U_j)_{i_j i_{j+1}}
                      \frac{P(t_j)}{t_j-x_{i_j}}\right).
\]
The coefficient of $t^{n-1-a}$ in $P(t)/(t-x_i)$ is a polynomial
in $x_i$ of degree at most $a$, by polynomial division. Thus the
coefficient at powers $n-1-a_j$ is a linear combination of
$\tr(X^{b_1}U_1\cdots X^{b_h}U_h)$ with $0\leq b_j\leq a_j$.
It vanishes for $\sum_j a_j\leq2n+\eta-L$. The total degree is
therefore at most
\[
                  h(n-1)-(2n+\eta-L+1).
\]
This gives the first assertion, also for sums of products with a
common length bound by linearity. For $h=L=3$ the bound is $n-1-\eta$.
The interpolant is zero on each coincidence plane. For instance,
setting $s=t$ gives a polynomial of degree at most $n-1$ in each
remaining variable that vanishes at every pair of nodes by the
zero diagonals. Dividing by the three linear factors gives
\eqref{eq:odd-grid-triangle}. Interchanging $i,j$ reverses both
$Z$ factors with no net sign, while $D$ contributes its transpose
sign and $\Delta$ changes sign. For three skew letters the same
argument applies to every transposition.
\end{proof}

\paragraph{The first nonzero moment.}
For a nonzero $F$ in \eqref{eq:odd-grid-triangle} define
\begin{equation}
 m=\deg_z F,\qquad q=n-3-m,\qquad
 H(s,t)=[z^m]F,\qquad W(s,t)=(t-s)H(s,t).
 \label{eq:odd-first-order}
\end{equation}
Here $[z^m]$ denotes coefficient extraction. We have $q\geq1$,
$\deg H\leq q-1$ and $\deg W\leq q$. Comparing leading coefficients
in Lagrange interpolation gives
$\sum_k f(x_k)/p_k=[z^{n-1}]f(z)$ for $\deg f\leq n-1$.
Multiply \eqref{eq:odd-grid-triangle} by $x_k^a/p_k$ and sum over
$k$. The degree in $z$ of $z^a\Delta F$ first reaches $n-1$ at
$a=q$, so
\begin{equation}
 p_i p_j D_{ij}(ZX^aZ)_{ji}
     =\begin{cases}
         0,&0\leq a<q,\\
         W(x_i,x_j),&a=q .
       \end{cases}
 \label{eq:odd-overlap}
\end{equation}
The nonzero polynomial $W$ cannot vanish on the entire grid since
$q<n$. Thus $q$ is the first order at which $ZX^aZ$ is nonzero on
an edge of $D$.

\subsection{Positive weights and the exclusion of mixed triangles}

For the current pair $D,Z$ write
\[
 M_i(D)=\{k:D_{ik}=0\},\qquad N_i(Z)=\{k:Z_{ik}\ne0\}.
\]
Call $i$ active when $W(x_i,t)\not\equiv0$. Some row is active.
For an active $i$, \eqref{eq:odd-overlap} gives
$|M_i(D)|\leq\deg_t W\leq q$. Also $|N_i(Z)|\geq n-2-m=q+1$.
Indeed choose $j$ with $W(x_i,x_j)\ne0$. Then $F(x_i,x_j,z)$
has degree $m$, and all but at most $m$ of the $n-2$ other nodes
give a nonzero product $D_{ij}Z_{jk}Z_{ki}$.

\begin{lemma}[A vanishing weighted row sum]\label{lem:odd-row}
Suppose $|M_i(D)|\leq q$. Set $a_i=q-1$ for an active $i$ and
$a_i=q$ otherwise. For $j\in N_i(Z)$ and any polynomial $f$ of
degree at most $a_i$ vanishing at the nodes of $M_j(D)\cap N_i(Z)$,
\begin{equation}
                    \sum_k Z_{ik}^2 f(x_k)=0 .
                    \label{eq:odd-positive-row}
\end{equation}
In particular, let $A(s,t)$ be a nonzero real polynomial with
$e=\deg_s A$, $g(t)=[s^e]A(s,t)$, and
\[
 A(x_j,x_k)=0\quad
   (j\in N_i(Z),\ k\in M_j(D)\cap N_i(Z)).
\]
If $|N_i(Z)|>\max(e,\deg g)$, then
\begin{equation}
                    \deg_t A+\deg g>a_i .
                    \label{eq:odd-row-degree}
\end{equation}
\end{lemma}
\begin{proof}
By \eqref{eq:odd-overlap}, row $i$ of $Zf(X)Z$ is supported on
$M_i(D)$. This includes the term of degree $q$ when $i$ is inactive,
since $W(x_i,t)\equiv0$ and $ZX^qZ$ is symmetric. For $0\leq b<q$,
\[
 \sum_{k\in M_i(D)} (Zf(X)Z)_{ik}x_k^b Z_{kj}
       =(Zf(X)ZX^bZ)_{ij}=(Zf(X)(ZX^bZ))_{ij}=0 .
\]
On the right only indices in $N_i(Z)\cap M_j(D)$ could contribute,
and $f$ vanishes there. Inverting the Vandermonde matrix on $M_i(D)$
isolates $(Zf(X)Z)_{ii} Z_{ij}=0$, since $i\in M_i(D)$.
As $Z_{ij}\ne0$ and $Z^{\mathsf T}=\pm Z$, this is
\eqref{eq:odd-positive-row}.

If $\deg_t A+\deg g\leq a_i$, take $f(t)=A(x_j,t)g(t)$. Then
$\sum_k Z_{ik}^2A(s,x_k)g(x_k)$ is a polynomial of degree at most
$e$ vanishing at more than $e$ distinct $s=x_j$. Its coefficient of
$s^e$ is $\sum_k Z_{ik}^2g(x_k)^2>0$, since $g$ cannot vanish at
all the neighbors. This contradiction proves \eqref{eq:odd-row-degree}.
\end{proof}

\begin{lemma}[Surviving triangles]\label{lem:odd-mixed}
Under the trace conditions through length $2n$, every triangle of
$\Gamma_Y$ has $S_0$ zero and $C$ nonzero on all three edges.
\end{lemma}
\begin{proof}
\emph{One symmetric edge and two letters of the same kind.}
Take $D=S_0$ and $Z=S_0$ or $C$. If $F\ne0$, then $H$ is alternating
in $s,t$. It vanishes at $(x_j,x_k)$ whenever $k\in M_j(S_0)$,
by \eqref{eq:odd-overlap} for $j\ne k$ and alternation for $j=k$.
Put $h=\deg_s H=\deg_t H$. Then
\[
                h+\deg([s^h]H)\leq\deg H\leq q-1 .
\]
For an active row $i$ there are at least $q+1$ neighbors in $Z$.
The inequality contradicts \eqref{eq:odd-row-degree} with $A=H$.
This excludes products of types $S_0S_0S_0$ and $S_0CC$.

\emph{Two symmetric edges and one skew edge.}
Take $D=C$, $Z=S_0$. Call $k$ a center if $T_{ijk}\ne0$ for some
$i,j$. At a center $k$, $F(s,t,x_k)$ is nonzero. For each $l\ne k$
with $(S_0)_{kl}=0$, it is divisible by $(s-x_l)(t-x_l)$. Indeed, setting
either variable to $x_l$ gives at least $n-2$ zeros in the other
variable, more than the degree. Hence
\[
  2(n-1-|N_k(S_0)|)\leq n-4,\qquad |N_k(S_0)|\geq(n+2)/2 .
\]
The support of $S_0$ has no triangle by the first case. Adjacent
vertices have disjoint neighbor sets, so two centers cannot be
adjacent in this support. Thus every nonzero product has a center
at $k$ and noncenters at $i,j$.

If there are $c$ centers, $F$ is consequently divisible by
\[
   \prod_{l\ \mathrm{center}}\bigl((s-x_l)(t-x_l)\bigr)
   \prod_{l\ \mathrm{noncenter}}(z-x_l).
\]
For each asserted factor, fixing the indicated variable leaves
zero values for all pairs of other distinct nodes different from
the fixed one. Interpolate first in one free variable using $n-2$
values, then in the other using $n-1$. The specialized polynomial
is identically zero. The product has degree $n+c>n-4$, so $F=0$.
This excludes $CS_0S_0$. Cyclically relabeling the triangle covers
every product containing $S_0$. On each edge of $\Gamma_Y$ at least
one of $S_0,C$ is nonzero, proving the assertion.
\end{proof}

\subsection{The skew triangle and the uniform upper bound}

If parity fails despite vanishing through length $2n$, the loop test and
\cref{lem:odd-long-cycle,lem:odd-mixed} leave a skew triangle.
For the rest of the upper-bound argument take $D=Z=C$ and let
$\Gamma$ be the support graph of $C$. Use the abbreviations
\[
 N_i=N_i(C),\quad M_i=M_i(C),\quad R=\max_i|M_i|,\quad B_a=CX^aC .
\]
In particular $i\in M_i$. The polynomial $F$ is nonzero and fully
symmetric. Equations \eqref{eq:odd-first-order} and
\eqref{eq:odd-overlap} give
\begin{equation}
 \begin{aligned}
 q&=\min\{a\geq0:C_{ij}(B_a)_{ji}\ne0\text{ for some }i,j\}
     =n-3-m,\\
 W(x_i,x_j)&=p_i p_j C_{ij}(B_q)_{ji}.
 \end{aligned}
 \label{eq:odd-q}
\end{equation}
Define
\[
       r=\deg_s W=\deg_t W,\qquad d=q-r,\qquad E(t)=[s^r]W(s,t).
\]
Since $W$ is alternating, $[s^rt^r]W=0$. Since $F$ is symmetric,
its degree in every variable is $m$. Consequently
\begin{equation}
      1\leq r\leq\min(q,m+1),\qquad \deg E\leq\min(d,r-1).
      \label{eq:odd-leading}
\end{equation}

\begin{proposition}[Uniform bound and equality of degrees]
\label{prop:odd-uniform}
For $n\geq3$ we have $L_{\rm odd}(n)\leq2n+1$.
If a skew triangle survives at length $2n$ for $n\geq5$, then
\begin{equation}
        \deg E=d<r,\qquad \deg W=q,\qquad \deg F=n-4 .
        \label{eq:odd-full-degree}
\end{equation}
\end{proposition}
\begin{proof}
For $n=3,4$ use $3n-3\leq2n+1$ from \cref{thm:finite-odd}.
For $n\geq5$ take an active row of the surviving triangle polynomial.
It has at least $q+1$ neighbors. The zeros of $W$ on all missing
edges allow us to use \eqref{eq:odd-row-degree} with $A=W$, giving
$r+\deg E>q-1$. By \eqref{eq:odd-leading} this forces
$\deg E=q-r=d<r$. In particular the term $s^rt^d$ occurs in $W$,
so $\deg W=q$. Thus $\deg H=q-1$ and
$\deg F\geq m+q-1=n-4$, proving \eqref{eq:odd-full-degree}.
If the traces vanish through $2n+1$, \cref{lem:odd-grid} with
$\eta=1$ forces $\deg F\leq n-5$, a contradiction. The loop and
cycle arguments now exclude failure of parity.
\end{proof}

\begin{lemma}[Bounds at every vertex]\label{lem:odd-vertices}
Suppose $n\geq5$, all odd traces vanish through length $2n$ and
$\Gamma$ contains a triangle. Every vertex is active, and
\begin{equation}
 R\leq r\leq q,\qquad 2R+q\leq n-1,\qquad
 3R\leq n-1,\qquad |N_i|\geq q+2\quad\text{for every }i .
 \label{eq:odd-all-vertices}
\end{equation}
\end{lemma}
\begin{proof}
\emph{Eliminating inactive rows.}
If $z$ is inactive, $W(s,x_z)\equiv0$ by alternation, so
$E(x_z)=0$. At most $d$ vertices can be inactive. If $|M_z|\leq q$,
then $|N_z|\geq n-q=m+3>r$. For this row
\eqref{eq:odd-row-degree} with $A=W$ would give
$r+\deg E>q$, contradicting \eqref{eq:odd-full-degree}.

Thus $|M_z|\geq q+1>d$. Choose an active $i\in M_z$.
Skew symmetry gives $z\notin N_i$. Divide out the missing node by
taking
\[
         A(s,t)=\frac{W(s,t)}{t-x_z},\qquad
         [s^r]A(s,t)=\frac{E(t)}{t-x_z}.
\]
Both quotients are polynomials. At $s=x_j$ with $j\in N_i$ the
required zeros on $M_j\cap N_i$ are unchanged. We have
$|N_i|\geq q+1>r$, but $\deg_t A+\deg([s^r]A)=q-2$, again
contradicting \eqref{eq:odd-row-degree}. This rules out every
inactive row. The missing nodes of row $i$ are roots of the
nonzero $W(x_i,t)$, so $R\leq r$. Also
$|N_i|\geq n-r\geq n-m-1=q+2$.

\emph{The local degree bound.}
Fix $i$ and put $h=|M_i|$ and $b_i(t)=\prod_{k\in M_i\setminus\{i\}}(t-x_k)$.
For each such $k$, $F(x_i,x_k,z)\equiv0$ by its $n-2$ distinct
zeros away from $x_i,x_k$. Symmetry gives the factors in both
variables. Activity ensures that $F(x_i,s,t)$ is nonzero. Hence
\[
 A(s,t)=\frac{(s-t)F(x_i,s,t)}{b_i(s)b_i(t)}
 \quad\text{is alternating and nonzero},\qquad
 \deg A\leq n-1-2h .
\]
For $j\in N_i$ and $k\in M_j\cap N_i$ both denominators are
nonzero. The missing edge $jk$ gives $A(x_j,x_k)=0$ when
$j\ne k$, and the numerator vanishes also for $j=k$.
If $\deg A<q$, then $e=\deg_s A=\deg_t A$ and
$e+\deg([s^e]A)\leq\deg A\leq q-1$. Since $|N_i|\geq q+2$,
this violates \eqref{eq:odd-row-degree}. Thus $q\leq n-1-2h$.
Maximizing over $i$ gives $2R+q\leq n-1$. Finally $R\leq q$
implies $3R\leq n-1$.
\end{proof}

\subsection{Connected components of the union of the moment supports}

An entry of $B_a=CX^aC$ can appear first at a different exponent
on each edge. We therefore study paths in the union $\mathcal B$
of the support graphs of $B_0,\ldots,B_{q-1}$. The definition of $q$
excludes a common edge of $\mathcal B$ and $\Gamma$. We need to
exclude even a path in $\mathcal B$ joining the ends of a $\Gamma$-edge.

\begin{figure}[!htbp]
\centering
\begin{tikzpicture}[
  x=1cm,y=1cm,line cap=round,line join=round,
  every node/.style={inner sep=1pt,font=\small},
  heading/.style={font=\small\bfseries},
  vertex/.style={circle,minimum size=7.6mm,draw=inkblue,
    line width=.65pt,fill=white,text=inkblue},
  link/.style={draw=eulerR!60!inkblue,line width=1pt},
  group/.style={draw=eulerJ!14,line width=28pt,
    preaction={draw=eulerJ!56,line width=29.2pt}},
  emphasis/.style={draw=eulerPTO,line width=1.65pt}]
% All five edges require opposite signs.
\node[heading] at (0,2.88) {(a) Five-cycle in $\Gamma_Y$};
\foreach \k/\ang in {1/234,2/162,3/90,4/18,5/-54}{
  \coordinate (p\k) at (\ang:1.62);
  \node at (\ang:2.23) {$v_{\k}$};
}
\draw[link] (p1)--(p2)--(p3)--(p4)--(p5);
\draw[emphasis,dash pattern=on 3pt off 2.5pt] (p5)--(p1);
\foreach \k in {1,3,5} \node[vertex,fill=softblue] at (p\k) {$+$};
\foreach \k in {2,4} \node[vertex,fill=eulerJ!12] at (p\k) {$-$};
\node at (0,-2.55) {$\epsilon_{v_1}=\epsilon_{v_5}$};
% The order of the eigenvalues agrees with the diagonal in the lift.
\def\oddgroups{%
  \foreach \k in {1,...,7}
    \coordinate (z\k) at ({90-360*(\k-1)/7}:1.77);
  \filldraw[fill=eulerJ!14,draw=eulerJ!56,line width=.6pt]
    (z1) circle (14.3pt);
  \foreach \i/\j in {2/3,4/5,6/7} \draw[group] (z\i)--(z\j);
}
\def\oddnodes{%
  \foreach \k/\val in {1/0,2/-1,3/1,4/-2,5/2,6/-3,7/3}
    \node[vertex] at (z\k) {$\val$};
}
\begin{scope}[xshift=5.25cm]
  \node[heading] at (0,2.88) {(b) Skew support $\Gamma$};
  \oddgroups
  % The 18 edges of K_{1,2,2,2}, grouped by their first part.
  \foreach \j in {2,...,7} \draw[link,line width=.58pt] (z1)--(z\j);
  \foreach \i in {2,3}
    \foreach \j in {4,...,7} \draw[link,line width=.58pt] (z\i)--(z\j);
  \foreach \i in {4,5}
    \foreach \j in {6,7} \draw[link,line width=.58pt] (z\i)--(z\j);
  \draw[emphasis] (z1)--(z3)--(z6)--cycle;
  \oddnodes
  \node at (0,-2.55) {$\Gamma=K_{1,2,2,2}$};
\end{scope}
\begin{scope}[xshift=10.50cm]
  \node[heading] at (0,2.88) {(c) Early moments $\mathcal B$};
  \oddgroups
  \foreach \i/\j in {2/3,4/5,6/7}
    \draw[draw=eulerJ!70!black,line width=1.5pt] (z\i)--(z\j);
  \oddnodes
  \node at (0,.24) {$q=2$};
  \node at (0,-.24) {$b=4$};
  \node at (0,-2.55) {$7-1=2(4-1)$};
\end{scope}
\end{tikzpicture}
\caption[Odd cycles and the components of the early moments]{%
Odd cycles and the components of the early moments.
In (a) the dashed edge violates the sign condition for parity.
In (b) and (c) the vertices are labelled by the eigenvalues $x_i$
of $X$ in \cref{ex:odd-seven}. Shading groups equal values of
$x_i^2$. The skew matrix $C$ joins every pair in different groups.
The off-diagonal supports of $B_0,B_1$ together join only the three
pairs within groups. Thus $b=4$ counts the components of $\mathcal B$,
and $q=2$ is the first exponent for which $B_q$ shares an edge with
$\Gamma$.}
\label{fig:odd-support}
\end{figure}
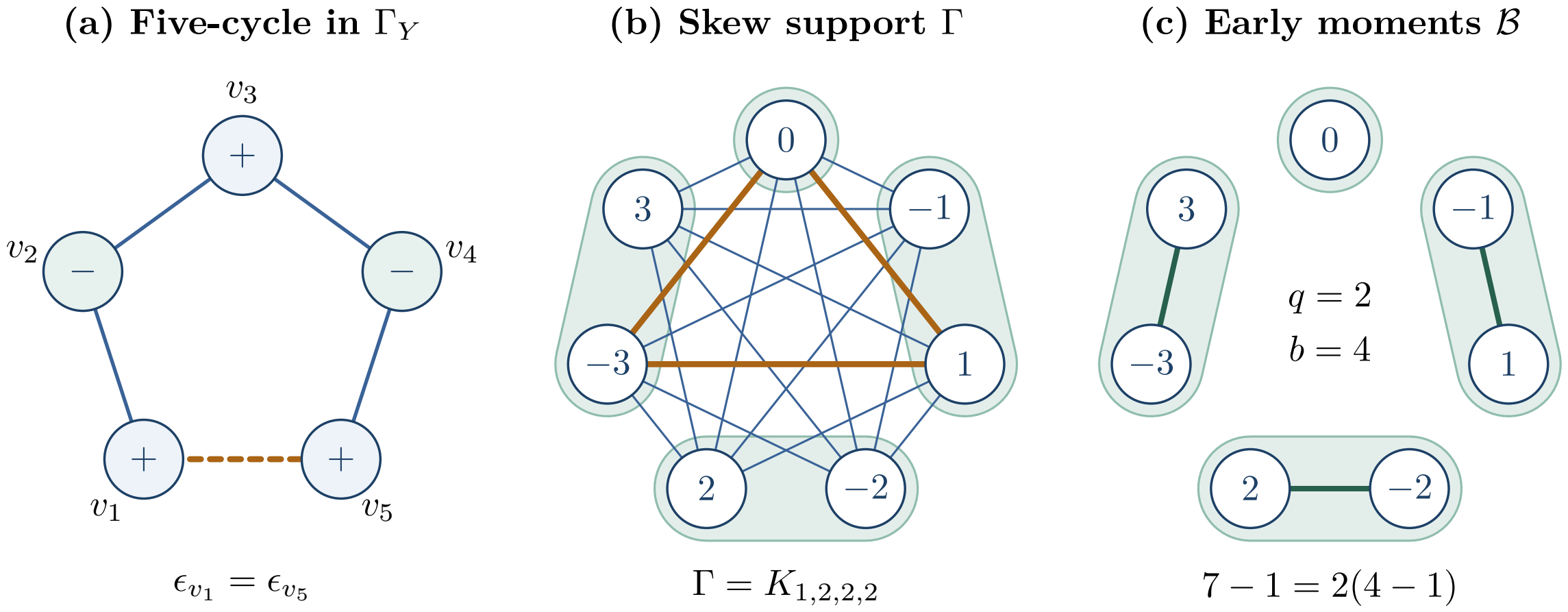

Compare the same seven vertices in \cref{fig:odd-support}(b) and (c).
The highlighted triangle takes one vertex from each of three
different components of $\mathcal B$. The proof below explains
why this separation is forced whenever a triangle survives
through length $2n$.

% Two support graphs on identical vertices in panels (b) and (c).

\begin{theorem}[Connected-component bound]\label{thm:odd-component}
Under the hypotheses of \cref{lem:odd-vertices}, each connected
component $K$ of $\mathcal B$ is independent in $\Gamma$. In particular,
\[
                 |K|\leq \min_{i\in K}|M_i|\leq R\leq q .
\]
\end{theorem}

\begin{proof}
For $0\leq h\leq q$ define
\[
 T_i(h)=\{j:(B_e)_{ij}\ne0\text{ for some }0\leq e<h\},
 \qquad T_i=T_i(q)\subseteq M_i .
\]
These sets record the diagonal as well, since
$(B_0)_{ii}=-\sum_j C_{ij}^2<0$ gives $i\in T_i(h)$ whenever $h>0$.
For $j\in T_i$ let $w(i,j)$ be the least exponent $e$ giving a
nonzero entry. The symmetry of $B_e$ gives $w(i,j)=w(j,i)$.

Suppose some component contains both ends of a $\Gamma$-edge.
Let $\ell$ be the least distance in $\mathcal B$ between the ends of
any such edge. Then $\ell\geq2$. We call a path of length $\ell$ in
$\mathcal B$ with ends adjacent in $\Gamma$ a \emph{minimizing path}.
Every such path is shortest between its ends, so each of its subpaths
also realizes the distance between its own ends.

\emph{Step 1. Rotating a minimizing path.}
For any two vertices $u,v$ put
\[
 S(u,v)=T_u\cap N_v,\qquad
 S_e(u,v)=\{i\in S(u,v):(B_e)_{ui}\ne0\}.
\]
For $0\leq e,b<q$, associativity gives
\begin{equation}
 \begin{aligned}
 \sum_{i\in S(u,v)}(B_e)_{ui} C_{iv}x_i^b
  &=(B_eX^bC)_{uv}=(CX^eB_b)_{uv}\\
  &=\sum_{j\in S(v,u)}C_{uj}(B_b)_{jv}x_j^e .
 \end{aligned}
 \label{eq:odd-path-moments}
\end{equation}
If $S(u,v)$ is nonempty, choose any $e<q$ for which $S_e(u,v)$
is nonempty. Its size is at most $R\leq q$ by \cref{lem:odd-vertices}.
The left side of \eqref{eq:odd-path-moments} cannot vanish for all
$0\leq b<|S_e(u,v)|$, since the Vandermonde matrix on those nodes
is invertible and each coefficient $(B_e)_{ui}C_{iv}$ is nonzero.
Thus $S(v,u)$ is nonempty and
\begin{equation}
  1+\min_{j\in S(v,u)}w(v,j)\leq |S_e(u,v)|\leq |S(u,v)|.
  \label{eq:odd-path-rotate}
\end{equation}

Given a minimizing path $v_0,\ldots,v_\ell$, take $u=v_1$ and
$v=v_\ell$. Then $v_0\in S(u,v)$. We may replace $v_0$ by any
$i\in S(u,v)$, or drop $v_0$ and append a vertex
$v_{\ell+1}\in S(v,u)$ of least order from $v_\ell$. Both operations
give minimizing paths. Indeed the new ends are adjacent in $\Gamma$,
and any diagonal step or repeated vertex would shorten the walk below
$\ell$. We call the second operation a rotation. Its new edge satisfies
\[
                 1+w(v_\ell,v_{\ell+1})\leq |S(v_1,v_\ell)|
\]
by \eqref{eq:odd-path-rotate}.

\emph{Step 2. A lower bound from interpolation.}
For a minimizing path $\pi=(v_0,\ldots,v_\ell)$ set
\[
         a_t=w(v_{t-1},v_t),\qquad
         \lambda(\pi)=\sum_{t=1}^\ell(1+a_t).
\]
Fix its last two vertices $u=v_{\ell-1}$ and $v=v_\ell$ in this
order. For $0\leq t\leq\ell-2$ let $D_t$ collect the vertices
in position $t$ on all minimizing paths with this ending.
Their distances to $u$ are $\ell-1-t$, which are distinct and
strictly less than $\ell$. Hence the sets $D_t$ are pairwise disjoint
and lie in $M_u\setminus\{u,v\}$. Since $u,v\in M_u$, the polynomials
\[
 f_t(x)=\prod_{j\in D_t\setminus\{v_t\}}
            \frac{x-x_j}{x_{v_t}-x_j}
 \quad\text{satisfy}\quad
 \sum_{t=0}^{\ell-2}\deg f_t\leq R-2-(\ell-1)=R-\ell-1 .
\]
Take the factors in increasing order of $t$ in
\[
 U=B_{a_\ell},\qquad
 V=C\prod_{t=0}^{\ell-2}\bigl(f_t(X)B_{a_{t+1}}\bigr).
\]
Before insertion of the $f_t$, each nonzero summand in $U_{uv}V_{vu}$
traces a walk of $\ell$ steps in $\mathcal B$, possibly including
diagonal steps, closed by one edge of $\Gamma$. Minimality rules out
diagonal steps and repetitions. The $f_t$ thus isolate the chosen path,
giving
\[
 U_{uv}V_{vu}
    =C_{v_\ell v_0}\prod_{t=1}^\ell(B_{a_t})_{v_{t-1}v_t}\ne0 .
\]
There are $2\ell+1$ copies of $C$ and the combined length is at most
\[
 L=2\ell+1+\sum_{t=1}^\ell a_t+\sum_{t=0}^{\ell-2}\deg f_t
       \leq R+\lambda(\pi).
\]
By \cref{lem:odd-grid} and linearity the interpolant of
$p_i p_j U_{ij}V_{ji}$ has total degree at most $L-3$. With the
second variable fixed at $x_v$, it is nonzero at $x_u$ and vanishes
at every $x_i$ with $i\in N_v$, since $a_\ell<q$. Thus
$n-R\leq |N_v|\leq L-3$. As $3R\leq n-1$, we obtain
\begin{equation}
                  \lambda(\pi)\geq n+3-2R>R .
                  \label{eq:odd-path-lower}
\end{equation}

For $\ell=2$ write $\pi=(i,u,v)$. Now $D_0\subseteq M_u\cap N_v$,
so $\deg f_0\leq |M_u\cap N_v|-1$. Substituting
$L\leq4+a_1+a_2+|M_u\cap N_v|$ into $n-|M_v|\leq L-3$ gives
\begin{equation}
 \begin{aligned}
 a_1+a_2
 &\geq n-1-|M_v|-|M_u\cap N_v|=n-1-|M_u\cup M_v|\\
 &\geq q+|M_u\cap M_v|\geq q+2 .
 \end{aligned}
 \label{eq:odd-path-two}
\end{equation}
Here $2R+q\leq n-1$ by \cref{lem:odd-vertices}, and
$u,v\in M_u\cap M_v$.

\emph{Step 3. Paths with at least three edges.}
Suppose $\ell\geq3$. Perform $\ell$ rotations, producing
$v_0,\ldots,v_{2\ell}$. At step $t$, for $0\leq t<\ell$, let
\[
                   A_t=S(v_{t+1},v_{t+\ell}).
\]
For each $z\in A_t$ the path $z,v_{t+1},\ldots,v_{t+\ell}$ is
minimizing. Its subpath ending at $v_\ell$ shows that the distance
from $z$ to $v_\ell$ equals $\ell-t$. Thus the $A_t$ are disjoint.
They all lie in $M_{v_{\ell-1}}$. Indeed for $t\leq\ell-2$ the distance
to $v_{\ell-1}$ is $\ell-1-t<\ell$. For $t=\ell-1$ it is at most
two via $v_\ell$, again strictly less than $\ell$.

The final minimizing path $\pi'=(v_\ell,\ldots,v_{2\ell})$ consists
of precisely the appended edges. By \eqref{eq:odd-path-rotate},
\[
 \lambda(\pi')=\sum_{t=0}^{\ell-1}
       \bigl(1+w(v_{t+\ell},v_{t+\ell+1})\bigr)
   \leq\sum_{t=0}^{\ell-1}|A_t|
   \leq |M_{v_{\ell-1}}|\leq R ,
\]
contradicting \eqref{eq:odd-path-lower}.

\emph{Step 4. Finding two consecutive edges of least order.}
We are left with $\ell=2$. The last distance estimate in Step~3
can now equal $\ell$, so we use the stronger
\eqref{eq:odd-path-two}. Call an edge of $\mathcal B$
\emph{participating} if it occurs in a minimizing path. Let $a$ be
the least order of any participating edge.

For each participating edge $uv$, at least one of $S(u,v),S(v,u)$
is nonempty, hence both are by \eqref{eq:odd-path-rotate}. Each edge
from $u$ to $S(u,v)$ or from $v$ to $S(v,u)$ participates, since it
forms a minimizing path together with $uv$. Thus every nonempty
$S_e(u,v)$ has size at least $a+1$ by \eqref{eq:odd-path-rotate}.
In particular, at least $a+1$ members of $T_u$ have order at least $a$,
so at every endpoint $u$ of a participating edge,
\begin{equation}
                  |T_u(a)|\leq q-a-1 .
                  \label{eq:odd-path-early}
\end{equation}

Choose a participating edge $ij$ of order $a$ and choose
$k\in S(j,i)$ minimizing $c=w(j,k)$. The path $i,j,k$ is minimizing,
so $c\geq a$. For every $y\in S(i,j)$, the path $y,i,j$ gives
$w(i,y)\geq q+2-a$ by \eqref{eq:odd-path-two}. Since $k\in S_c(j,i)$,
\eqref{eq:odd-path-rotate} gives
\[
                |S_c(j,i)|\geq 1+\min_{y\in S(i,j)}w(i,y)
                             \geq q+3-a .
\]
On the other hand $i\in S_a(j,k)$, whence $|S_a(j,k)|\geq a+1$.
Every member of the first set has order exactly $c$ from $j$ by
minimality of $c$. Every member of the second has order exactly $a$
by minimality of $a$. If $c>a$, these two disjoint subsets of
$T_j$ would have at least $q+4$ members altogether. Hence $c=a$,
and applying \eqref{eq:odd-path-two} to $i,j,k$ gives $2a\geq q+2$.

\emph{Step 5. A local moment estimate for paths with two edges.}
Set $s=q-a-1$. Then $s<a$ by $2a\geq q+2$, and $s\geq1$ by
\eqref{eq:odd-path-early} since $a>0$ and $u\in T_u(a)$.
For every edge $uv$ of $\mathcal B$ we have
\begin{equation}
                          T_u(a)\subseteq M_v .
                          \label{eq:odd-path-missing}
\end{equation}
Indeed a member of $T_u(a)\cap N_v$ would start a minimizing path
ending in $u,v$ with first edge of order below $a$.

For any endpoint $u$ of a participating edge and any $z\in N_u$,
we claim that
\begin{equation}
                  |T_z(s)\cap N_u|\geq \lceil a/2\rceil .
                  \label{eq:odd-path-positive}
\end{equation}
Take a polynomial $p$ of degree less than $a$ vanishing at the nodes
of $D=T_z(s)\cap N_u$. For $0\leq b<s$,
\[
 \sum_{h\in T_u(a)}(Cp(X)C)_{uh}\,x_h^b C_{hz}
   =(Cp(X)CX^bC)_{uz}=(Cp(X)B_b)_{uz}=0 .
\]
The first equality uses the support of row $u$ of $Cp(X)C$.
The last follows because only indices in $D$ can contribute.
Since $|T_u(a)|\leq s$, Vandermonde inversion in $b$ isolates
$(Cp(X)C)_{uu}C_{uz}=0$, hence $\sum_h C_{uh}^2p(x_h)=0$.
If $|D|<\lceil a/2\rceil$, the polynomial
$p(t)=\prod_{h\in D}(t-x_h)^2$ would have degree less than $a$
and would give a strictly positive sum, as $|N_u|\geq q+2>|D|$.
This proves \eqref{eq:odd-path-positive}.

Return to $i,j,k$ from Step~4 and choose $y\in S(i,j)$.
The path $y,i,j$ shows that $y$ is an endpoint of a participating
edge. Applying \eqref{eq:odd-path-positive} to $(u,z)=(i,k)$ and
$(y,j)$ gives two sets
\[
                      T_k(s)\cap N_i,\qquad T_j(s)\cap N_y
\]
of size at least $\lceil a/2\rceil$ each. Both lie in $M_k\cap M_j$
by \eqref{eq:odd-path-missing} on $jk$ and $s<a$. They are disjoint
because \eqref{eq:odd-path-missing} on $ij$ gives $T_j(s)\subseteq M_i$.
Thus $|M_j\cap M_k|\geq 2\lceil a/2\rceil\geq a$. Applying
\eqref{eq:odd-path-two} to $i,j,k$ once more yields
\[
                  2a\geq q+|M_j\cap M_k|\geq q+a ,
\]
contrary to $a<q$.

No minimizing path exists. Each component $K$ is therefore independent
in $\Gamma$, so $K\subseteq M_i$ for every $i\in K$. The asserted
size bound follows from \cref{lem:odd-vertices}.
\end{proof}

\subsection{From connected components to common moments}
\label{sec:odd-block-moments}

We continue under the hypotheses of \cref{thm:odd-component}.
The integer $q$ measures the first overlap of $B_a=CX^aC$ with the
support of $C$. We shall show that it also measures the degree of a
polynomial whose level sets on the nodes $x_i$ are the components of
$\mathcal B$. The arithmetic restriction on $n$ will follow by counting
these level sets.

Write $I_1,\ldots,I_b$ for the components of the off-diagonal support
of $-C^2$, and put $a_j=|I_j|$. Call the $I_j$ the fine components
and the components of $\mathcal B$ the coarse components. Each coarse
component is a union of fine components, since $B_0=C^2$. Recall that
\begin{equation}
 \begin{gathered}
 I_j\subseteq K,\quad K\text{ a coarse component}
 \quad\Longrightarrow\quad
 a_j\leq |K|\leq R\leq r\leq q,\\
 |N_i|\geq n-R>2n/3,\qquad
 d=q-r=\deg E<r,\qquad n=m+r+d+3\geq 2r+d+2.
 \end{gathered}
 \label{eq:odd-block-bounds}
\end{equation}
Here $3R\leq n-1$ and $r\leq m+1$. Every coarse component is
independent in $\Gamma$. In particular, $C$ has zero diagonal blocks
in both partitions.

For each $I_j$ choose an isometry $U_j$ from a real Euclidean space
$F_j$ onto the range of the corresponding block of $-C^2$. Set
\[
 U=\bigoplus_{j=1}^b U_j,\qquad A=U^{\mathsf T}CU,\qquad
 S=(-A^2)^{1/2},\qquad J=AS^{-1},\qquad V=US .
\]
The inverse in this definition exists because $-C^2=CC^{\mathsf T}$
has the same range as $C$, the orthogonal complement of $\ker C$. Thus
$C=UAU^{\mathsf T}$ and $A$ is invertible and skew-symmetric.
Since $S^2=U^{\mathsf T}(-C^2)U$, the positive definite matrix
$S$ is block diagonal and commutes with $A$. Hence $J^{\mathsf T}=-J$ and $J^{\mathsf T}J=I$. Define
\begin{equation}
 \begin{aligned}
 T_a&=U^{\mathsf T}X^aU=\bigoplus_j T_a^{(j)},&
 Z_a&=V^{\mathsf T}X^aV=ST_aS=\bigoplus_j Z_a^{(j)},\\
 U^{\mathsf T}B_aU&=AT_aA=-J Z_a J^{\mathsf T}
 &&(a\geq0).
 \end{aligned}
 \label{eq:odd-block-matrices}
\end{equation}

\begin{lemma}[Coincidence of the partitions]\label{lem:odd-block-types}
The fine and coarse partitions coincide. All $F_j$ have the same
dimension $p$. In suitable orthonormal bases the matrices $Z_a^{(j)}$
are independent of $j$ for each $0\leq a<q$, and the same holds for
$T_a^{(j)}$.
\end{lemma}
\begin{proof}
\emph{The commutant on one component.}
For $i\in I_j$ let $u_i$ and $z_i$ denote the transposes of the
corresponding rows of $U_j$ and $V_j=U_jS_j$, respectively. Then
\[
 T_a^{(j)}=\sum_{i\in I_j}x_i^a u_i u_i^{\mathsf T},\qquad
 Z_a^{(j)}=\sum_{i\in I_j}x_i^a z_i z_i^{\mathsf T}.
\]
The $z_i$ span $F_j$ and their Gram matrix is the $j$th block of
$VV^{\mathsf T}=-C^2$. In particular each $z_i$ is nonzero, since
$(-C^2)_{ii}=\sum_k C_{ik}^2>0$. Their graph of nonorthogonal pairs
is connected by definition of $I_j$. The resulting irreducibility
of the rank-one family is a special case, after complexification,
of \cite[Theorem~3.2]{LongstaffRankOne}. We give the commutant
argument here. As $a_j\leq q$, Vandermonde
inversion recovers every $z_i z_i^{\mathsf T}$ from the matrices
$Z_a^{(j)}$ with $0\leq a<q$. If a real matrix $D$ commutes with
these rank-one matrices, then
\[
 Dz_i=\lambda_i z_i,\qquad D^{\mathsf T}z_i=\lambda_i z_i .
\]
Taking the inner product with $z_k$ gives
$(\lambda_i-\lambda_k)z_i^{\mathsf T}z_k=0$. Connectivity and spanning
force $D$ to be scalar. The symmetric family $(Z_a^{(j)})_{a<q}$ is
therefore irreducible, since the orthogonal projector onto a common
invariant subspace would commute with it.

\emph{Equivalence and size.}
Call two fine components of the same type if their ordered families
$(Z_a^{(j)})_{a<q}$ are orthogonally equivalent. For two different
components of one type, equality of the traces gives
\[
 \sum_{i\in I_j}x_i^a\|z_i\|^2
   =\sum_{i\in I_l}x_i^a\|z_i\|^2\qquad(0\leq a<q).
\]
Since the supports are disjoint and the weights positive, Vandermonde
inversion would give a contradiction if their union had at most $q$
nodes. Hence
\begin{equation}
 a_j+a_l\geq q+1\qquad(j\ne l\ \text{of the same type}).
 \label{eq:odd-block-pair}
\end{equation}
Each coarse component thus contains at most one copy of each type.

\emph{Counting copies.}
For a coarse component $K$ put $F_K=\bigoplus_{I_j\subseteq K}F_j$,
and let $\Pi_K$ be the orthogonal projector onto $J^{\mathsf T}F_K$.
By \eqref{eq:odd-block-matrices}, $JZ_aJ^{\mathsf T}$ preserves $F_K$
for $0\leq a<q$. Thus $\Pi_K$ commutes with all these $Z_a$.

For a type $\tau$ denote by $E_\tau$ the sum of its $h_\tau$ copies,
each of dimension $p_\tau$, and by $s_\tau$ their total number of nodes.
Each block of a commuting projector intertwines the two corresponding
families. A nonzero intertwiner $D$ is invertible by irreducibility
applied to its kernel and image. Symmetry implies that
$D^{\mathsf T}D$ commutes with the source family. It is therefore
scalar, so a positive multiple of $D$ is an orthogonal equivalence.
Consequently there are no blocks between distinct types. After
orthogonal identification within a type, the scalar commutant shows
that each restriction $\Pi_K|_{E_\tau}$ has the form
$H_{K,\tau}\otimes I_{p_\tau}$ and has rank a multiple of $p_\tau$.
As $\sum_K\Pi_K=I$, at most $h_\tau$ coarse components have
$\Pi_K|_{E_\tau}\ne0$.

All neighbors of a vertex of type $\tau$ lie in these components.
Indeed, $\Pi_K|_{E_\tau}=0$ implies $J E_\tau\perp F_K$, so
$C=UJSU^{\mathsf T}$ has zero entries between $K$ and type $\tau$.
By \eqref{eq:odd-block-bounds}, $h_\tau R>2n/3$ and hence
$h_\tau\geq3$. Summing \eqref{eq:odd-block-pair} over all pairs
of copies gives
\[
 (h_\tau-1)s_\tau\geq\binom{h_\tau}{2}(q+1),
 \qquad s_\tau\geq h_\tau(q+1)/2>n/3 .
\]
Thus every coarse component has $\Pi_K|_{E_\tau}\ne0$ for every
type. Otherwise all $s_\tau$ nodes would lie in $M_i$ for $i\in K$,
contrary to $|M_i|\leq R<n/3$.

The number of coarse components is therefore at most $h_\tau$ and
also at least $h_\tau$ by \eqref{eq:odd-block-pair}. Every coarse
component contains exactly one copy of each type. If two types
occurred, any two coarse components would together contain at least
$2(q+1)$ nodes by \eqref{eq:odd-block-pair}, exceeding $2q$.
There is just one type, so the partitions coincide.

Finally, align the $Z_a^{(j)}$ by orthogonal equivalence.
Since $Z_0^{(j)}=S_j^2$, the positive square roots $S_j$ coincide.
Then $T_a^{(j)}=S_j^{-1}Z_a^{(j)}S_j^{-1}$ are also equal for $a<q$.
\end{proof}

\begin{lemma}[A common matrix and a common polynomial vector]
\label{lem:odd-block-vector}
In the bases of \cref{lem:odd-block-types} there is an invertible
$p\times p$ matrix $D$ such that
\begin{equation}
 \begin{gathered}
 A_{jl}=\alpha_{jl}D,\qquad D^{\mathsf T}=\sigma D,\qquad
 \sigma\in\{1,-1\},\\
 \alpha_{jj}=0,\qquad \sum_h\alpha_{jh}\alpha_{hl}=0\quad(j\ne l).
 \end{gathered}
 \label{eq:odd-block-D}
\end{equation}
There is a polynomial vector $v(t)=\sum_{a=0}^L v_a t^a$ with
$v_L\ne0$ whose entries have no nonconstant common factor, such that
\begin{equation}
 u_i=\rho_i v(x_i),\qquad \rho_i\ne0,\qquad
 a_j\geq d+1+2L\quad(1\leq j\leq b).
 \label{eq:odd-block-vector}
\end{equation}
The measures $\nu_j=\sum_{i\in I_j}\rho_i^2\delta_{x_i}$ have the
same moments of orders $0,\ldots,q+2L-1$.
\end{lemma}
\begin{proof}
\emph{The matrix factor.}
The projector onto $JF_l=J^{\mathsf T}F_l$ has $(j,k)$ block
$J_{jl}J_{kl}^{\mathsf T}$. By the preceding proof each such block
is scalar in the aligned bases. In particular, if $J_{jl}\ne0$ then
$J_{jl}J_{jl}^{\mathsf T}$ is a positive multiple of $I_p$.
Thus the nonzero blocks in a fixed column are invertible and mutually
proportional. This holds also for $A_{jl}=J_{jl}S_l$.

The graph on the groups with edges $A_{jl}\ne0$ is connected and
contains a triangle. Indeed any two vertices of $\Gamma$ have a common
neighbor since $|N_i|>2n/3$, and the given triangle occupies three
distinct groups. The nonzero blocks in each column of $A$ span a
line of matrices. Across an edge the lines are transposes of one
another by skew symmetry. Traversing a triangle shows that its lines
are invariant under transposition. Connectivity gives a single line
spanned by an invertible $D$ with $D^{\mathsf T}=\sigma D$, where
$\sigma^2=1$. Now $A_{jj}=0$ by independence, and
$(A^2)_{jl}=D^2\sum_h\alpha_{jh}\alpha_{hl}=0$ for $j\ne l$ by
block diagonality of $S^2$. This proves \eqref{eq:odd-block-D}
without requiring all cross blocks to be nonzero.

\emph{The vector factor.}
For $j\ne l$ let $P_{jl}(t)=\prod_{i\in I_j\cup I_l}(t-x_i)$ and put
\[
 H_{jl}(t)=P_{jl}(t)
 \left(\sum_{i\in I_j}\frac{u_i u_i^{\mathsf T}}{t-x_i}
       -\sum_{i\in I_l}\frac{u_i u_i^{\mathsf T}}{t-x_i}\right).
\]
At infinity the coefficient of $t^{-a-1}$ inside the parentheses is
$T_a^{(j)}-T_a^{(l)}$, zero for $a<q$. Hence
$\deg H_{jl}\leq a_j+a_l-q-1$. At every node of these two groups the
matrix equals $\pm P_{jl}'(x_i)u_i u_i^{\mathsf T}$ and has rank one.
Every minor of order two has degree at most
$2(a_j+a_l-q-1)<a_j+a_l$, as $a_j,a_l\leq q$.
The minors vanish identically. We can therefore write
\[
 H_{jl}(t)=s_{jl}(t)v_{jl}(t)v_{jl}(t)^{\mathsf T}
\]
with $s_{jl}$ polynomial and $v_{jl}$ a primitive polynomial vector.
This is the symmetric rank-one case of polynomial rank
factorization, cf.~\cite[Theorem~3.11(i)]{DmytryshynDopicoVanDooren}.
For a direct proof, divide a nonzero column by the greatest common divisor of its
entries. All columns are rational multiples of the resulting vector.
The reduced denominator of any such multiple divides every entry of
the vector and is constant. Symmetry gives the stated factorization
by applying the same argument to the row factor.

We have $2\deg v_{jl}\leq a_j+a_l-q-1\leq a_j-1$. For two pairs
sharing $I_j$, the vectors are collinear at all $a_j$ nodes in $I_j$,
since there they both span the corresponding $u_i$. All minors of
their two-column matrix have degree at most $a_j-1$ and vanish
identically. Primitivity makes the two vectors constant multiples of
one another. Connecting pairs through common indices gives one vector
$v(t)$ for all pairs, with scalar factors absorbed in $s_{jl}$.
Thus $u_i=\rho_i v(x_i)$ with $\rho_i\ne0$, and
\[
 2L\leq a_j+a_l-q-1\leq a_j+r-q-1=a_j-d-1 .
\]

\emph{The additional moments.}
Replacing $u_i u_i^{\mathsf T}$ by $\rho_i^2$ in the formula for
$H_{jl}$ gives the polynomial $s_{jl}$. In fact the two scalar
polynomials have the same values $\pm P_{jl}'(x_i)\rho_i^2$ at the
$a_j+a_l$ nodes, and both degrees are below $a_j+a_l$. Since
$\deg s_{jl}\leq a_j+a_l-q-1-2L$, division by $P_{jl}$ gives
\[
 \sum_{i\in I_j}\frac{\rho_i^2}{t-x_i}
 -\sum_{i\in I_l}\frac{\rho_i^2}{t-x_i}
 =O(t^{-q-2L-1})\qquad(t\to\infty).
\]
Expansion at infinity proves the asserted equality of moments.
\end{proof}

\subsection{Scalar moments and the factorization of \texorpdfstring{$n-1$}{n-1}}
\label{sec:odd-block-divisor}

For a measure $\mu$ and polynomial $f$, write $\mu[f]=\int f\,\mathrm{d}\mu$.
Recall the alternating polynomial $W$ and its coefficient $E$,
\[
 W(x_i,x_k)=p_i p_k C_{ik}(B_q)_{ki},\qquad
 p_i=P'(x_i),\qquad E(t)=[s^r]W(s,t).
\]
At order $q$ the matrix $B_q$ has a nonzero entry on a $C$-edge.
This first overlap will let us convert vector factors into scalar weights.

\begin{lemma}[Scalar weights]\label{lem:odd-block-weights}
There are positive weights $w_i$ such that
$\mu_j=\sum_{i\in I_j} w_i\delta_{x_i}$ have the same moments
through order $q-1$. Let $\mathcal L$ be the space of real
polynomials $f$ of degree at most $r$ for which $f(x_i)/(p_iw_i)$
is constant on each $I_j$. Then $\mathcal L$ contains $E$ and
at least two independent multiples of
$\ell(t)=v(t)^{\mathsf T}D v_L$ with quotients of degree
at most $r-L$.
\end{lemma}
\begin{proof}
Put $K(s,t)=v(s)^{\mathsf T}D v(t)$. By \cref{lem:odd-block-vector},
\[
 T_q^{(j)}=\sum_{a,c=0}^{L}v_a v_c^{\mathsf T}\nu_j[t^{q+a+c}]
 =T_*+y_jv_L v_L^{\mathsf T},\qquad y_j=\nu_j[t^{q+2L}],
\]
where all terms except $a=c=L$ are common to the groups.
For $l\ne j$, \eqref{eq:odd-block-D} cancels the contribution of
$T_*$ to $(AT_qA)_{lj}$. Thus for $i\in I_j$, $k\in I_l$ and
$j\ne l$,
\[
 \begin{aligned}
 C_{ik}&=\rho_i\rho_k\alpha_{jl}K(x_i,x_k),\\
 (B_q)_{ki}
   &=\rho_k\rho_i\,v(x_k)^{\mathsf T} Dv_L v_L^{\mathsf T}D v(x_i)
                    \sum_h\alpha_{lh}\alpha_{hj}y_h\\
   &=\sigma\rho_k\rho_i\ell(x_k)\ell(x_i)
                    \sum_h\alpha_{lh}\alpha_{hj}y_h .
 \end{aligned}
\]
In a common group $C_{ik}=0$. In both cases we obtain
\begin{equation}
 \begin{aligned}
 W(x_i,x_k)&=
  p_i\rho_i^2\ell(x_i)\,p_k\rho_k^2\ell(x_k)\,K(x_i,x_k)\beta_{jl},\\
 \beta_{jl}&=\sigma\alpha_{jl}\sum_h\alpha_{lh}\alpha_{hj}y_h .
 \end{aligned}
 \label{eq:odd-block-grid}
\end{equation}
For every $i$, $W(x_i,t)$ is a nonzero polynomial of degree at most
$r<n$, so some grid value in its row is nonzero. Consequently
$\ell(x_i)\ne0$ for every $i$. Moreover, a nonzero value and its
negative at the transposed position give $\beta_{jl}\beta_{lj}\ne0$.
Since $\beta_{jj}=\beta_{ll}=0$, $\rank\beta\geq2$.

Set $w_i=\rho_i^2\ell(x_i)^2>0$. Because $\deg\ell\leq L$,
$\mu_j[f]=\nu_j[\ell^2 f]$ is independent of $j$ whenever $\deg f<q$.
To recover polynomials with the required values, fix $j$ and set
\[
 H_i(t)=\frac{W(x_i,t)}{p_i\rho_i^2\ell(x_i)}\qquad(i\in I_j).
\]
For $i,i'\in I_j$ the polynomial
$H_i(t)K(x_{i'},t)-H_{i'}(t)K(x_i,t)$ vanishes at every node by
\eqref{eq:odd-block-grid}. Its degree is at most $r+L<n$ by
\eqref{eq:odd-block-bounds} and \eqref{eq:odd-block-vector}.
Hence $H_i(t)/K(x_i,t)$ is the same rational function $Q_j(t)$ for
all $i\in I_j$. This quotient is polynomial. In fact the vectors
$v(x_i)$ in the group span $\R^p$ because the $u_i$ do. Since $D$
is invertible, the polynomials $K(x_i,t)$ in that group span the
entries of the primitive vector $v(t)$. The reduced denominator
divides every one of these entries and is therefore constant.
Each $K(x_i,t)$ has degree $L$ with leading coefficient $\ell(x_i)$,
so $\deg Q_j\leq r-L$.

For each $k\in I_l$, spanning also gives some $i\in I_j$ with
$K(x_i,x_k)\ne0$, since $Dv(x_k)\ne0$. Cancelling at that pair yields
\[
 Q_j(x_k)=\beta_{jl}p_k\rho_k^2\ell(x_k),\qquad
 (Q_j\ell)(x_k)=\beta_{jl}p_kw_k .
\]
Thus $Q_j\ell\in\mathcal L$, and the span of these polynomials
has dimension at least two by the rank of $\beta$. Finally,
alternation and the leading coefficient of $K(x_i,t)$ give
\[
 E(x_i)=-[t^r]W(x_i,t)=-p_iw_i[t^{r-L}]Q_j(t)\qquad(i\in I_j).
\]
This proves $E\in\mathcal L$.
\end{proof}

\begin{lemma}[A polynomial constant on each component]
\label{lem:odd-block-quotient}
We have $d=0$, $r=q$, $L=0$ and $p=1$. For every
$G\in\mathcal L$ independent of $E$, the quotient $Q=G/E$ is a
polynomial of degree $q$ taking a constant value $c_j$ on each
$I_j$. These values are pairwise distinct.
\end{lemma}
\begin{proof}
\emph{The quotient on the nodes.}
By \cref{lem:odd-block-weights} we may choose $G\in\mathcal L$
independent of $E$. Write
\begin{equation}
 E(x_i)=e_jp_iw_i,\qquad G(x_i)=g_jp_iw_i\qquad(i\in I_j).
 \label{eq:odd-block-values}
\end{equation}
As $2d<r+d=q$, the moments $\mu_j[E^2]$ have one common value $M$.
It is positive because $E$ cannot vanish at all $n$ nodes.
Thus each $e_j\ne0$, and $E$ is nonzero at every node. With
$c_j=g_j/e_j$ we have $G(x_i)=c_jE(x_i)$ on $I_j$.
At least two $c_j$ differ. Otherwise $G$ and $E$ would be
proportional at $n>r$ nodes and hence as polynomials.

\emph{Simple roots of $E$.}
If $d>0$ and $\deg f<d$, then $Ef$ and $Gf$ have degree less
than $q$, so their integrals against $\mu_j$ are independent of $j$.
Since $\mu_j[Gf]=c_j\mu_j[Ef]$, the variation of $c_j$ forces
$\mu_j[Ef]=0$. Thus $E$ is orthogonal to all lower degrees for
$\sum_j\mu_j$. It has $d$ distinct real roots. Indeed, if the product
of the linear factors corresponding to its distinct real sign-changing
roots had degree less than $d$, multiplication of $E$ by that product
would give a polynomial of constant nonzero sign on all nodes,
contradicting orthogonality.

\emph{Polynomial divisibility.}
Put $a=n-2-2r+d=m-r+1+2d\geq2d$. For every polynomial $f$ of
degree at most $a$ we can choose $h$ of degree at most $a-d$ such
that $\mu_j[f]=\mu_j[Eh]$ for all $j$. Indeed divide $f$ by $E$.
The remainder of degree less than $d$ has a common integral $u$
against all $\mu_j$. Adding $(u/M)E$ to the quotient absorbs this
integral and respects the degree bound. When $d=0$ use direct
division. Consequently,
\[
 \sum_j\frac{g_j^2}{e_j}\mu_j[f]
 =\sum_j g_j\mu_j[Gh]
 =\sum_i\frac{G(x_i)^2h(x_i)}{p_i}=0,
\]
where the last equality follows from Lagrange interpolation since
$\deg(G^2h)\leq2r+a-d=n-2$.

Let $H$ interpolate $H(x_i)=p_iw_i g_j^2/e_j$ for $i\in I_j$,
with $\deg H<n$. Taking $f=1,t,\ldots,t^a$ in the preceding
identity gives $\sum_i H(x_i)x_i^k/p_i=0$ for $0\leq k\leq a$.
The Lagrange formula
$H(t)=\sum_i H(x_i)P(t)/(p_i(t-x_i))$ then gives zero for the
$a+1$ highest coefficients, since $[t^{n-1-k}]\bigl(P(t)/(t-x_i)\bigr)$
is a polynomial of degree at most $k$ in $x_i$. Thus
$\deg H\leq n-2-a=2r-d$. We have $EH=G^2$ at all nodes by
\eqref{eq:odd-block-values}. Both sides have degree at most
$2r<n$, so this is a polynomial identity. The simple-root property
of $E$ yields $E\mid G$.

\emph{The degrees and the block rank.}
Now $Q=G/E$ has degree at most $r-d$ and takes value $c_j$ on
$I_j$. If $\deg Q<q$, the common moments would force
$c_j=\mu_j[Q]/\mu_j[1]$ to be independent of $j$. Therefore
$q\leq\deg Q\leq r-d=q-2d$, proving $d=0$, $r=q$ and $\deg Q=q$.
In particular, $E$ is a nonzero constant and every member of
$\mathcal L$ of degree less than $r$ is a multiple of $E$.

The span of the $Q_j\ell$ in \cref{lem:odd-block-weights} has
dimension at least two, so cancellation of the coefficient of $t^r$
gives a nonzero member of degree less than $r$. This member is
constant and divisible by $\ell$, hence $\ell$ is constant.
If $L>0$, each $Q_j\ell$ would have degree at most $r-L<r$,
so all would be constant, a contradiction. Thus $L=0$.
The vectors $u_i=\rho_i v(x_i)$ in each group span $F_j$ and are
all proportional, giving $p=1$.

Finally, if $c_j=c_l$ for two distinct groups, the nonzero polynomial
$Q-c_j$ of degree $q$ would have at least $a_j+a_l\geq q+1$ roots by
\eqref{eq:odd-block-pair}. This proves distinctness.
\end{proof}

The component bound and the scalar moment
identities force equality in the dimension count. For the
related sufficient size for scalar compressions of diagonal
operators see \cite[Lemma~2.9]{WeaverTuran} and the comparison in
\cref{sec:odd-priority}.
\begin{proposition}[The block structure forced by a skew triangle]
\label{prop:odd-blocks}
Under the hypotheses of \cref{thm:odd-component}, the $b$ components
of $\mathcal B$ are precisely the components of the support of $-C^2$.
The corresponding diagonal blocks of $-C^2$ have rank one, and
$\Gamma$ is complete multipartite with these components as its parts.
Moreover,
\begin{equation}
 \boxed{n-1=q(b-1),\qquad b\geq4\ \text{even}.}
 \label{eq:odd-block-divisibility}
\end{equation}
\end{proposition}
\begin{proof}
The partitions agree by \cref{lem:odd-block-types} and the rank of
each block is $\dim F_j=p=1$ by \cref{lem:odd-block-quotient}.
The compressed matrix $A$ is now an invertible skew-symmetric matrix
of size $b$, so $b$ is even. The triangle requires at least three
parts, hence $b\geq4$.

\emph{Cross entries.}
By \eqref{eq:odd-block-values}, $p_iw_i=E/e_j$ on $I_j$ with
$E$ a nonzero constant. In \eqref{eq:odd-block-grid} both $K$ and
$\ell$ are now constant, so for fixed $i$ the polynomial $W(x_i,t)$
is constant on the nodes of each group. Every polynomial of degree
at most $q$ with this property is affine in $Q$. Indeed subtract a
multiple of $Q$ to lower its degree below $q$. The common moments
then give the same value in every group, and $n>q$ gives constancy
as a polynomial. Since $W(x_i,x_i)=0$ and $[t^q]W(x_i,t)=-E\ne0$,
\[
 W(x_i,t)=\gamma_i\bigl(Q(t)-Q(x_i)\bigr),\qquad \gamma_i\ne0 .
\]
Distinct group values imply $W(x_i,x_k)\ne0$ on every pair from
different groups. The identity $W(x_i,x_k)=p_i p_k C_{ik}(B_q)_{ki}$
forces all such $C_{ik}\ne0$. Independence gives the zero entries
within groups.

One can now check the common moments directly in the rank-one
representation. Here $A_{jl}\ne0$ for $j\ne l$ and $A^2$ is diagonal.
Since it commutes with $A$, it equals $-\kappa I_b$ with $\kappa>0$.
For $a<q$, put $D_a=AT_aA$, which is diagonal by
\eqref{eq:odd-block-matrices}. Then $D_aA=-\kappa AT_a$ gives
$(D_a)_{jj}=-\kappa(T_a)_{ll}$ for every $l\ne j$.
Thus all $(T_a)_{ll}=\sum_{i\in I_l}u_i^2x_i^a$ agree. These are
the normalized scalar moments, because $u_i^2$ and $w_i$ are both
constant positive multiples of $\rho_i^2$ and $U_l^{\mathsf T}U_l=1$.

\emph{The inequality $n-1\leq q(b-1)$.}
For $\deg f\leq n-2$, Lagrange interpolation gives
\[
 \sum_{j=1}^b e_j\mu_j[f]=E\sum_{i=1}^n\frac{f(x_i)}{p_i}=0.
\]
If $q(b-1)\leq n-2$, take $f=Q^k$ for $0\leq k<b$. Dividing by
the common positive mass $\mu_j[1]$ gives $\sum_j e_j c_j^k=0$.
The $c_j$ are distinct, so Vandermonde inversion forces all
$e_j=0$, a contradiction.

\emph{The inequality $q(b-1)\leq n-1$.}
For each group consider the polynomial
\[
 \Phi_j(z)=(Q(z)-c_j)\sum_{i\in I_j}\frac{w_i}{z-x_i}
       =\sum_{i\in I_j} w_i\frac{Q(z)-Q(x_i)}{z-x_i}.
\]
The divided difference has degree at most $q-1$ in $x_i$.
By the common moments, $\Phi_j$ is the same polynomial for every $j$.
It has degree $q-1$ in $z$ because its leading coefficient is
the leading coefficient of $Q$ times the common positive mass.
From the first expression it is divisible by each polynomial
\[
 \frac{Q(z)-c_j}{\prod_{i\in I_j}(z-x_i)} .
\]
These polynomials are pairwise coprime since the $c_j$ are distinct.
Their degrees sum to $\sum_j(q-a_j)=bq-n$, so $bq-n\leq q-1$.
This gives the reverse inequality and proves
\eqref{eq:odd-block-divisibility}.
\end{proof}

\paragraph{When is the extra letter necessary?}
By \eqref{eq:odd-block-divisibility} every failure at cutoff $2n$
requires an odd divisor $b-1\geq3$ of $n-1$. In particular, no such
failure is possible for $n=2^k+1$ with $k\geq2$. To prove the converse
we now construct pairs in which the groups are the level sets of a
Chebyshev polynomial. The notation in the examples is local.

\subsection{Sharp examples in even dimension and their Chebyshev lifts}

The construction starts in even dimension $N$. It forces a large
number of copies of $X$ in any odd word of nonzero trace. Counting
the copies of this one letter is what allows the construction to
pass from $N$ to $q(N-1)+1$.

At size four compare the obstruction in
\cite[Supplement, Eqs.~(44)--(45)]{WangGuoImaginarity}.
The construction here works in every even size and bounds the
number of occurrences of $X$ alone.
\begin{proposition}[Even dimensions]\label{prop:odd-even-example}
For each $N=2m\geq4$ there exist a real symmetric $X$ with simple
spectrum and a real skew-symmetric $J$ with $J^2=-I$ such that every
odd word of nonzero trace in $X,J,J^{\mathsf T}$ contains at least
$2N-2$ copies of $X$. The shortest such word has length $2N+1$.
In particular $L_{\rm odd}(N)=2N+1$.
\end{proposition}

\begin{proof}
\emph{Choice of the matrices.}
Regard $\C^m$ as $\R^N$ with inner product
$\operatorname{Re}(u^\dagger v)$. Write $Kz=z^*$ for conjugation
and set
\[
 J=\mathrm i I,\qquad D=\diag(1,\ldots,m),\qquad B=DK,\qquad
 \lambda_j=j^2,\qquad Q(t)=\prod_{j=1}^m(t-\lambda_j).
\]
Choose either square root in each coordinate of $v\in\C^m$ and put
\[
 v_j^2=\frac{\lambda_j+\mathrm i}{jQ'(\lambda_j)},\qquad
 A=vv^\dagger,\qquad X=B+\varepsilon A,\qquad
 0<\varepsilon<\frac{1}{2\|v\|^2}.
\]
In real and imaginary coordinates $B=\diag(D,-D)$, while $A$
is self-adjoint for the real inner product. Thus $X$ is real
symmetric. The eigenvalues $\pm1,\ldots,\pm m$ of $B$ are separated
by at least one. Each moves by at most $\varepsilon\|v\|^2<1/2$
under the perturbation, so the spectrum remains simple.
Multiplication by $\mathrm i$ satisfies $J^{\mathsf T}=-J$ and $J^2=-I$.
We take $Y=J$ and suppress transposes at the cost of an overall sign.

\emph{Compression to one complex dimension.}
Expand each $X$ as $B+\varepsilon A$. Since $JA=AJ$ and $JB=-BJ$,
we can move every $J$ to the right, leaving a single $J$ up to sign.
An odd number of $B$'s gives an antilinear operator, whose real trace
vanishes because conjugation by $J$ negates it. If there is no $A$
and the number of $B$'s is even, $B^{2a}J=\mathrm i D^{2a}$ has
zero real trace as well. Here and below the real trace of a
complex-linear operator is twice the real part of its complex trace.

For a term containing $A$, start the cyclic product at one such
factor and move the remaining $J$ back to the right if necessary.
Let $g_1,\ldots,g_h$ count the $B$'s in the successive gaps between
the $h$ copies of $A$, including the cyclic gap. Write $Uz=vz$
for $U\colon\C\to\C^m$, so that $A=UU^\dagger$. Cyclicity of the
real trace for rectangular factors and $JU=U\mathrm i$ give
\[
 \tr_{\R}\!\left(\left(\prod_{j=1}^h AB^{g_j}\right)J\right)
 =\tr_{\R}\!\left(\left(\prod_{j=1}^h U^\dagger B^{g_j}U\right)
                         \mathrm i\right),
\]
where the trace on the right acts on the complex line viewed as
$\R^2$. On this line,
\begin{align*}
 U^\dagger B^{2a}U&=\sum_{j=1}^m |v_j|^2\lambda_j^a,\\
 U^\dagger B^{2a+1}U&=b_aK,\qquad
 b_a=\sum_{j=1}^m j\lambda_j^a(v_j^*)^2
     =\sum_{j=1}^m\frac{\lambda_j^a(\lambda_j-\mathrm i)}
                              {Q'(\lambda_j)}.
\end{align*}
The sum $\sum_j\lambda_j^a/Q'(\lambda_j)$ is the coefficient of
$t^{m-1}$ in the remainder of $t^a$ modulo $Q$, by Lagrange
interpolation. It is zero for $a<m-1$, one for $a=m-1$, and
$\sum_j\lambda_j$ for $a=m$, by subtracting $Q$ from $t^m$. Hence
\[
 b_a=0\quad(0\leq a<m-2),\qquad
 b_{m-2}=1,\qquad b_{m-1}=\sum_j\lambda_j-\mathrm i .
\]

\emph{Counting the letters.}
The total number of $B$'s must be even, so the number of odd gaps
is even. If there are none, all compressed factors are real scalars.
If all odd gaps have the same length, their factors also multiply
to a real scalar because $(b_a K)^2=|b_a|^2I$. In both cases the
final multiplication by $\mathrm i$ gives zero real trace.
Thus a nonzero term needs two distinct odd gap lengths with nonzero
coefficients. The two smallest possible lengths are $2m-3$ and $2m-1$.
With at least two separating $A$'s, the number of copies of $X$ is
at least
\[
 (2m-3)+(2m-1)+2=4m-2=2N-2.
\]
A word with just one $J$ has trace $\tr_{\R}(X^aJ)=0$ by symmetry
of $X^a$. At least three $J$'s are therefore necessary, giving
the lower bound $2N+1$ on the total length.

To see directly that parity fails, the two shortest odd gaps give
\begin{equation}
 \tr_{\R}(AB^{2m-3}AB^{2m-1}J)
 =2\operatorname{Re}(\mathrm i\,b_{m-2}b_{m-1}^*)=-2 .
 \label{eq:odd-gap-trace}
\end{equation}
Indeed $A=(X-JXJ)/(2\varepsilon)$ and $B=(X+JXJ)/2$.
Substitution expands this trace into odd traces of words in $X,J$,
all with $2N-2$ copies of $X$ but possibly different numbers of
$J$'s. At least one is nonzero. This excludes parity and, together
with \cref{prop:odd-uniform}, proves the claimed cutoff.

\emph{An explicit shortest trace.}
For the lift we compute the trace itself. With $\ell=N-1=2m-1$,
\begin{equation}
 \boxed{\tr_{\R}(XJX^{\ell-1}JX^\ell J)=-8\varepsilon^2.}
 \label{eq:odd-even-shortest}
\end{equation}
Number the $2\ell$ positions of $X$ from $0$ to $2\ell-1$.
A $J$ follows each of the positions $0,\ell-1,2\ell-1$.
Equality in the letter count forces exactly two $A$'s, with gaps
$\ell-2$ and $\ell$. Let $p$ be the position of the $A$ preceding
the shorter gap. The other position is
$u=(p+\ell-1)\bmod 2\ell$. This counts each possible term once.

Let $r_j$ count the $J$'s preceding position $j$. It is odd precisely
for $1\leq j\leq\ell-1$. Moving the $J$'s to the right introduces
$(-1)^{r_p+r_u}$, since only the positions occupied by $B$ incur
signs and $\sum_j r_j=3\ell-1$ is even. Rotate the prefix before
$p$ to the end and pass $J^3$ through it. The prefix contains
$p-\mathbf 1_{\{u<p\}}$ copies of $B$, with $u<p$ precisely for
$p\geq\ell+1$. The resulting common trace is
$\tr_{\R}(AB^{\ell-2}AB^\ell J^3)=2$ by \eqref{eq:odd-gap-trace}.
The signs and their sums are
\[
 \begin{array}{c|ccccc}
 p & 0 & 1,\ldots,\ell-1 & \ell & \ell+1 & \ell+2,\ldots,2\ell-1\\
 \hline
 (-1)^{r_p+r_u+p-\mathbf 1_{\{u<p\}}}
   &-1&-(-1)^p&-1&-1&(-1)^p\\
 \text{sum} & -1&0&-1&-1&-1
 \end{array}
\]
since $\ell$ is odd. Multiplying the sum $-4$ by $2\varepsilon^2$
gives \eqref{eq:odd-even-shortest}.
\end{proof}

The scalar average over inverse branches is classical. Applying it
in each gap of an odd word gives a lift that preserves sharpness.
\begin{proposition}[Chebyshev lift]\label{prop:odd-lift}
Let $N\geq4$ be even and $q\geq1$ an integer. At dimension
$n=q(N-1)+1$ there is a real symmetric matrix with simple spectrum
and a real skew-symmetric second letter whose first nonzero odd trace
has length $2n+1$. Thus $L_{\rm odd}(n)=2n+1$ whenever $n-1$ has an
odd divisor greater than one.
\end{proposition}

\begin{proof}
\emph{Levels and nodes.}
Take the pair of \cref{prop:odd-even-example}. Choose a real orthogonal
$O$ diagonalizing $X$ and put
\[
 S=\alpha O^{\mathsf T}XO+\beta I=\diag(s_1,\ldots,s_N),
 \qquad C=O^{\mathsf T}JO,
\]
where $\alpha>0$ and $\beta\in\R$ send the minimum and maximum
eigenvalues to $-1$ and $1$. By expansion, odd traces with fewer
than $2N-2$ copies of $S$ still vanish. Failure of parity is preserved
because commuting with $S$ is equivalent to commuting with
$O^{\mathsf T}XO$.

Let $T_q(\cos\theta)=\cos(q\theta)$. For each $s_i$ take the
distinct roots of $T_q(t)=s_i$ as one group, giving a root of
multiplicity $r$ the weight $r/q$. Each level strictly between
$-1$ and $1$ has $q$ simple roots, one in each monotonic interval.
The two endpoint levels together have $q+1$ distinct roots
$\cos(j\pi/q)$, $0\leq j\leq q$. At interior extrema the cosine
has a quadratic turning point and $t=\cos\theta$ has nonzero
derivative, so these roots are double. At $t=\pm1$ the roots
are simple since $|T_q'(\pm1)|=q^2$ by the cosine formula. Thus
the total number of distinct nodes is
\[
 n=(N-2)q+(q+1)=q(N-1)+1 .
\]
Let $\widetilde X$ be diagonal with one entry for each distinct node.
Let $U\in\R^{n\times N}$ have in column $i$ the positive square
roots of the weights in group $i$ and zeros elsewhere. The groups
are disjoint and each has total weight one, so $U^{\mathsf T}U=I$.
Set $\widetilde Y=UCU^{\mathsf T}$.

\emph{Compression of powers.}
For the inverse-branch average with equal weights see
\cite[Sec.~II, proof of Theorem~1]{GeronimoVanAssche}.
The degree estimate is explicit in
\cite[Sec.~5, Eq.~(10) and its proof]{TotikInverse}.
Counting coincident branches at an endpoint gives exactly the
multiplicity weights used here. We derive the estimate by
Newton's identities.
For every $a\geq0$ we have
\begin{equation}
 U^{\mathsf T}\widetilde X^a U=p_a(S),\qquad
 \deg p_a\leq \lfloor a/q\rfloor .
 \label{eq:odd-lift-power}
\end{equation}
Here $p_a(s)$ is the mean of the $a$th powers of the roots of
$T_q(t)=s$, counted with multiplicity. Indeed, let $c_q=2^{q-1}$
be the leading coefficient of $T_q$, from the recurrence
$T_{j+1}=2tT_j-T_{j-1}$ with $T_0=1$, $T_1=t$. Write
\[
 c_q^{-1}(T_q(t)-s)
 =t^q+\sum_{j=1}^{q-1}d_jt^{q-j}+d_q(s),
 \qquad d_q(s)=c_q^{-1}(T_q(0)-s).
\]
Then $p_0=1$ and Newton's identities give
$q p_a+\sum_{j=1}^{a-1}d_j q p_{a-j}+a d_a=0$
for $1\leq a<q$, so these means are constant. For $a\geq q$,
multiply the equation at each root by $t^{a-q}$ and average to get
\[
 p_a(s)=-\sum_{j=1}^{q-1}d_j p_{a-j}(s)-d_q(s)p_{a-q}(s).
\]
Only the final coefficient depends on $s$, and it is affine.
Induction proves \eqref{eq:odd-lift-power}.

\emph{Vanishing and attainment.}
As $\widetilde Y$ is skew-symmetric, transposes affect only the
sign. Up to this sign and cyclic permutation, every odd trace has
the form
\[
 \tr\!\left(\prod_{j=1}^k \widetilde X^{a_j}\widetilde Y\right)
 =\tr\!\left(\prod_{j=1}^k p_{a_j}(S) C\right),
 \qquad k\ \text{odd},\quad a_j\geq0 .
\]
The equality follows by inserting $UCU^{\mathsf T}$ and moving
the last $U^{\mathsf T}$ to the front. If $\sum_j a_j<2n-2$,
then $\sum_j\lfloor a_j/q\rfloor<2N-2$ since $2n-2=q(2N-2)$.
Every term on the right therefore vanishes by
\cref{prop:odd-even-example}. This covers all words of length at
most $2n$ with $k\geq3$. For $k=1$ the trace vanishes by symmetry.

Selecting one node per group recovers the support graph of $C$
on those nodes, since each entry is multiplied by the positive
square roots of the two corresponding weights. Thus \cref{thm:bipartite} gives failure of
parity. The identity $T_q(\widetilde X)U=US$ also recovers each
original word trace in $S,C$ containing at least one $C$ by
substituting $T_q(\widetilde X),\widetilde Y$.

Finally the leading coefficient of $p_{qj}$ is $c_q^{-j}$.
Indeed, average $T_q(t)^j=s^j$ over the roots. All powers below
$qj$ contribute polynomials of degree less than $j$ by
\eqref{eq:odd-lift-power}, leaving $c_q^j p_{qj}(s)$ for the top
degree. With three skew letters and gaps $q,q(N-2),q(N-1)$,
the top powers in $S$ contribute a factor $c_q^{-(2N-2)}$.
Expanding $S$ contributes the further factor $\alpha^{2N-2}$,
as every term of smaller total degree in $X$ vanishes. By
\eqref{eq:odd-even-shortest} we obtain
\[
 \boxed{\tr\!\left(\widetilde X^q\widetilde Y
        \widetilde X^{q(N-2)}\widetilde Y
        \widetilde X^{q(N-1)}\widetilde Y\right)
    =-8\varepsilon^2(\alpha/c_q)^{2N-2}\ne0.}
\]
The length is $q(2N-2)+3=2n+1$. The matching upper bound is
\cref{prop:odd-uniform}. Given any odd divisor $d\geq3$ of $n-1$,
take $N=d+1$ and $q=(n-1)/d$.
\end{proof}

\begin{example}[Why size seven needs fifteen letters]\label{ex:odd-seven}
There is a particularly simple lift with $q=2$, $b=4$ and
$7-1=2(4-1)$. In place of the normalized Chebyshev polynomial take
$t^2=(T_2(t)+1)/2$. Use the skew matrix $Y_4$ of \cref{ex:odd-sharp}
and put
\[
 \begin{aligned}
 X&=\diag(0,-1,1,-2,2,-3,3),\qquad Y=UY_4U^{\mathsf T},\\
 U&=\left[e_1,\frac{e_2+e_3}{\sqrt2},
              \frac{e_4+e_5}{\sqrt2},\frac{e_6+e_7}{\sqrt2}\right].
 \end{aligned}
\]
As in \cref{fig:odd-support}(b), one vertex from each group
gives the complete graph on four vertices, so parity fails.
With $D=\diag(0,1,4,9)$ one has
\[
        U^{\mathsf T}X^{2a}U=D^a,\qquad
        U^{\mathsf T}X^{2a+1}U=0\qquad(a\geq0).
\]
Thus a nonzero odd trace requires even exponents in every cyclic gap
between successive $Y$'s. A single $Y$ has zero trace against every
power of $X$. With at least three $Y$'s and total length at most
fourteen, compression leaves at most five copies of $D$.

Cancel cyclically adjacent copies of $Y_4$ using $Y_4^2=-3I$.
One remaining copy gives zero. Three require three distinct positive
exponents by the determinant in \cref{ex:odd-sharp}, hence at least
six copies of $D$. Five separated copies require exactly five copies
of $D$ and give $\tr((DY_4)^5)=0$ by transposition and cyclicity.
More separated copies are impossible. At length fifteen, however,
\[
 \tr(X^2YX^4YX^6Y)
   =\tr(DY_4D^2Y_4D^3Y_4)
   =\prod_{i<j}(D_{jj}-D_{ii})=4320 .
\]
Here $B_0=-3UU^{\mathsf T}$ and $B_1=0$, while
$B_2=UY_4DY_4U^{\mathsf T}$ has a nonzero cross entry since
$(Y_4DY_4)_{12}=9-4=5$. Thus the first overlap really occurs at
$q=2$. In \cref{fig:odd-support}(c) the three edges of
$\mathcal B$ come from the off-diagonal entries of $-3UU^{\mathsf T}$,
giving component sizes $1,2,2,2$.
\end{example}

\subsection{Attainment of the optimal cutoff}
\label{sec:odd-attainment}
\begin{proof}[Proof of \cref{thm:odd-exact}]
A real parity forces every odd trace to vanish, as proved in
\cref{thm:finite-odd}. The cutoffs for $n\leq4$ follow from that theorem and
\cref{ex:odd-sharp}. For $n\geq5$, if all odd traces vanish through
$2n$ but parity fails, the loop test and \cref{lem:odd-long-cycle}
force a triangle, and \cref{lem:odd-mixed} makes it skew.
\Cref{thm:odd-component,prop:odd-blocks} then give
\[
           n-1=q(b-1),\qquad q\geq1,\qquad b\geq4\ \text{even}.
\]
If $n-1$ is a power of two this is impossible. Thus $2n$ suffices,
and the odd cycle in \eqref{eq:odd-length-bounds} attains it.
Otherwise write $n-1=qd$ with $d\geq3$ odd. Taking $N=d+1$ in
\cref{prop:odd-lift} gives a pair whose first nonzero odd trace
has length $2n+1$. This matches \cref{prop:odd-uniform}.
\end{proof}

For reference, the first twelve values are
\[
 \begin{array}{c|rrrrrrrrrrrr}
 n&1&2&3&4&5&6&7&8&9&10&11&12\\ \hline
 L_{\rm odd}(n)&1&2&6&9&10&13&15&17&18&21&23&25
 \end{array}
\]
The theorem concerns the maximum length needed among all inputs of
a given size. It does not require examining all such words when an
eigenbasis of $X$ is available. In that setting the two-coloring
test of \cref{thm:bipartite} suffices.

\subsection{An independent proof of the cutoff at size five}

At $n=5$ one can verify \eqref{eq:odd-exact} without the
component and block arguments. We give the full calculation
because it identifies the two possible directions of cancellation
among skew triangle products. The same argument improves the
elementary bound of \cref{thm:finite-odd} by two letters in every
size $n\geq5$.

The bound also follows from \cref{thm:odd-exact}. This independent
argument uses the alternating traces of three skew-symmetric letters
and interpolation on the neighbors of a cycle vertex. The size-five
lower bound is the cycle construction in \eqref{eq:odd-length-bounds}.
\begin{theorem}[An independent upper bound of $3n-5$]\label{thm:odd-sharper}
Let $n\geq5$, let $X=X^{\mathsf T}\in M_n(\R)$ have distinct
eigenvalues, and let $Y\in M_n(\R)$ be arbitrary. Then
$X+\mathrm iY\in\PP$ if and only if \eqref{eq:finite-odd} holds for
every word of total length at most $3n-5$ with an odd number of
letters from $\{Y,Y^{\mathsf T}\}$. In particular,
\begin{equation}
 \boxed{L_{\rm odd}(n)\leq3n-5\quad(n\geq5),\qquad
        L_{\rm odd}(5)=10.}
 \label{eq:odd-length-improved}
\end{equation}
\end{theorem}
\begin{proof}
Necessity at every length follows from \cref{thm:finite-odd}.
For sufficiency, assume the stated traces vanish. Work in a real
orthonormal eigenbasis with $X=\diag(x_1,\ldots,x_n)$ and
$x_1<\cdots<x_n$. As in the loop argument of \cref{thm:finite-odd},
the first $n$ equations $\tr(X^aY)=0$ for $0\leq a<n$ give
$Y_{ii}=0$ for all $i$. We will exclude every odd cycle in the
undirected support graph of \cref{thm:bipartite}.

\emph{Step 1. A triangle can use only the skew-symmetric part.}
Put
\[
 B=\tfrac12(Y+Y^{\mathsf T}),\qquad C=\tfrac12(Y-Y^{\mathsf T}).
\]
Both have zero diagonal. By multilinearity, each occurrence of
$Y$ or $Y^{\mathsf T}$ may be replaced independently by $B$ or
$C$ in the vanishing traces. An edge of the graph is present
exactly when at least one of $B_{ij},C_{ij}$ is nonzero.

For a triangle on a set $T$ of three vertices, let
$q_T(t)=\prod_{s\notin T}(t-x_s)$ and
$\omega_T=\prod_{s\in T}q_T(x_s)\ne0$. For $Z_1,Z_2,Z_3\in\{B,C\}$
and $d=0,1$, the degree bound $3(n-3)+3+d\leq3n-5$ gives
\[
 \begin{aligned}
  0&=\tr\bigl(X^d q_T(X)Z_1q_T(X)Z_2q_T(X)Z_3\bigr)\\
   &=\omega_T\sum_{(i,j,k)}x_i^d
                   (Z_1)_{ij}(Z_2)_{jk}(Z_3)_{ki}.
 \end{aligned}
\]
The sum runs over the six orderings of $T$. Every term involving
a vertex outside $T$ is killed by $q_T$, and repeated indices give
a zero diagonal entry. We consider the possible numbers of edges
where $B$ is nonzero.
\begin{itemize}
 \item If all three edges support $B$, take $(B,B,B)$ and $d=0$. All six
 terms in the sum equal the same nonzero product.
 \item If exactly two edges support $B$, write $ij$ for the remaining edge.
 Then $C_{ij}\ne0$. Taking $(C,B,B)$ and $d=1$ leaves only the
 two terms starting with $ij$ or $ji$. Their sum is
 $(x_i-x_j)C_{ij}B_{jk}B_{ki}\ne0$.
 \item If $ij$ is the only such edge, take $(B,C,C)$ and $d=0$.
 The two changes of sign from reversing the skew entries cancel,
 and the sum is $2B_{ij}C_{jk}C_{ki}\ne0$.
\end{itemize}
All three alternatives contradict the vanishing trace. Thus every
triangle must have $B$ zero and $C$ nonzero on all three edges.

\emph{Step 2. The skew triangle products lie in a two-dimensional
kernel.}
For $i<j<k$ write $z_{ijk}=C_{ij}C_{jk}C_{ki}$. This product is
unchanged by cyclic permutation and negated by reversal. Grouping
the six orders of each triple in a trace therefore gives
\begin{equation}
 \begin{aligned}
 0&=\tr(X^a C X^b C X^c C)
   =\sum_{i<j<k} z_{ijk}\,D_{abc}(x_i,x_j,x_k),\\
 D_{abc}(u,v,w)&=
  \det\begin{pmatrix}
   u^a&u^b&u^c\\ v^a&v^b&v^c\\ w^a&w^b&w^c
  \end{pmatrix},
 \quad\begin{gathered}
     0\leq a<b<c\leq n-1,\\ a+b+c\leq3n-8 .
 \end{gathered}
 \end{aligned}
 \label{eq:odd-skew-moments}
\end{equation}
Without the bound on $a+b+c$, the coefficient matrix is the
matrix of all order-three minors of the Vandermonde matrix
$V=(x_i^a)_{0\leq a<n,\,1\leq i\leq n}$. It is invertible
by Cauchy--Binet, since the corresponding matrix of minors of
$V^{-1}$ is its inverse. The bound removes precisely the rows
$(n-3,n-2,n-1)$ and $(n-4,n-2,n-1)$. The remaining equations
thus have a two-dimensional kernel.

Put $P(t)=\prod_{s=1}^n(t-x_s)$ and
$\Delta_{ijk}=D_{012}(x_i,x_j,x_k)=(x_j-x_i)(x_k-x_i)(x_k-x_j)$.
We claim that every solution has the form
\begin{equation}
 z_{ijk}=\frac{\Delta_{ijk}}{P'(x_i)P'(x_j)P'(x_k)}
      \bigl[\alpha+\beta(x_i+x_j+x_k)\bigr],
 \qquad \alpha,\beta\in\R .
 \label{eq:odd-skew-kernel}
\end{equation}
To verify this, recall the Lagrange interpolation identity
\[
 \sum_{i=1}^n \frac{x_i^d}{P'(x_i)}=0
 \qquad (0\leq d\leq n-2),
\]
obtained by comparing coefficients of $t^{n-1}$ in the interpolation
formula for $t^d$. Substitution of \eqref{eq:odd-skew-kernel} into
\eqref{eq:odd-skew-moments} gives a symmetric summand vanishing on
repeated indices, since the numerator contains two alternating
determinants. We can sum over all ordered triples and divide by six.
The numerator has total degree at most
$(3n-8)+3+1=3n-4<3(n-1)$. In each monomial at least one of the
three exponents is at most $n-2$. The sum over that index vanishes
by the interpolation identity. This proves the claim since the
vectors for $(\alpha,\beta)=(1,0),(0,1)$ are independent, as seen
by varying $k$ in the sum $x_i+x_j+x_k$ for $i=1,j=2$.

\emph{Step 3. No nonzero vector in this kernel comes from $C$.}
If some $C_{ij}=0$ with $i\ne j$, all triples containing that pair
give zero products. Choosing two distinct remaining vertices in
\eqref{eq:odd-skew-kernel} forces $\beta=0$ and then $\alpha=0$.
Thus a nonzero vector of products requires every off-diagonal
entry of $C$ to be nonzero. In that case all products are nonzero.

Consider just $F=\{1,2,3,4,5\}$ and let $s_F=\sum_{i\in F}x_i$.
For any $i\in F$, multiply the four products $z_{abc}$ with
$a<b<c$ in $F\setminus\{i\}$. Each is
$-C_{ab}C_{bc}C_{ac}$, so the four signs cancel and each edge
of the four vertices occurs twice. The product is positive.
In \eqref{eq:odd-skew-kernel} all the Vandermonde factors are
positive, while each $P'(x_j)$ for $j\in F\setminus\{i\}$ occurs
three times in the denominator. Since
$\operatorname{sgn}P'(x_j)=(-1)^{n-j}$, the sign of the denominator
is $(-1)^{3(4n-15+i)}=(-1)^{i+1}$. The triples in the product
are precisely $F\setminus\{i,j\}$ for $j\ne i$. Hence
\begin{equation}
 \operatorname{sgn}\!\prod_{j\in F\setminus\{i\}}
      \bigl[\alpha+\beta(s_F-x_i-x_j)\bigr]=(-1)^{i+1}
      \qquad(i\in F).
 \label{eq:odd-skew-signs}
\end{equation}

Form an auxiliary simple graph on $F$, joining $i$ and $j$ when
$\alpha+\beta(s_F-x_i-x_j)<0$. Its degrees are monotone in vertex
order. Indeed, for $i<j$ and any third vertex $k$, the difference
between the factors for $ik$ and $jk$ is $\beta(x_j-x_i)$,
whose sign is independent of $k$. The common edge $ij$ contributes
equally to both degrees if present. By \eqref{eq:odd-skew-signs}
the degree parities in order are even, odd, even, odd, even. Thus
the degrees must be strictly monotone, taking all five values
$0,1,2,3,4$. A vertex of degree four would have to be joined to
the vertex of degree zero. This contradiction rules out a nonzero
vector of products. Step~1 now excludes all triangles.

\emph{Step 4. Longer cycles.}
Suppose a shortest odd cycle $i_1,\ldots,i_\ell,i_1$ remains.
Then $\ell\geq5$. A chord would divide it into two shorter cycles,
one odd. Thus $i_1$ has just two neighbors on the cycle, and its
full neighbor set $N(i_1)$ has size at most $2+n-\ell$.
Use the polynomials from the proof of \cref{thm:finite-odd},
except that we now take
\[
 p_2(t)=\prod_{j\in N(i_1)\setminus\{i_2\}}
             \frac{t-x_j}{x_{i_2}-x_j}.
\]
Once $p_1(X)$ selects $i_1$, the next vertex must lie in $N(i_1)$,
so this polynomial suffices to force $i_2$. The same disjoint
distance classes $C_j$ for $3\leq j\leq\ell$ then isolate the
remaining vertices, with total degree at most $n-\ell$.
Choosing $Z_j\in\{Y,Y^{\mathsf T}\}$ to give nonzero entries
along the cycle as before, the trace of
$p_1(X)Z_1\cdots p_\ell(X)Z_\ell$ is the nonzero product of
those entries. Yet each word in its expansion has an odd number $\ell$
of occurrences of $Y$ or $Y^{\mathsf T}$ and total length bounded by
\[
 \ell+\sum_{j=1}^{\ell}\deg p_j
 \leq \ell+(n-1)+(n-\ell+1)+(n-\ell)
 =3n-\ell\leq3n-5 .
\]
This contradicts the trace hypothesis. The graph is bipartite,
so \cref{thm:bipartite} gives $X+\mathrm iY\in\PP$. At size five
the odd-cycle lower bound $2n=10$ in \eqref{eq:odd-length-bounds}
equals this upper bound.
\end{proof}

At $n=6$ this bound is also sharp, with $3n-5=2n+1=13$.
For $n\geq7$, \cref{thm:odd-exact} gives a strictly smaller cutoff.

\section{Exact detection lengths for Wang and Guo's trace test}
\label{sec:odd-wg}

When can a trace word detect that several Hermitian matrices
have no common real form in an orthonormal basis? How many
letters suffice whenever the test works?
The skew examples in \cref{thm:odd-exact} give a first lower
bound by multiplying the skew letter by $\mathrm i$. Already in
dimension five a general Hermitian letter can delay detection
further. We first exhibit the obstruction at five, then construct
it for all $d\geq3$. Two proofs of the upper bound explain the
roles of simple spectrum and of a single simple eigenvalue.
The second proof also leads to the unrestricted results for
pairs and triples.

\paragraph{The two detection lengths.}
Use $d$ for the dimension and $m$ for the number of matrices.
Following Wang and Guo~\cite[Tables~I--II and Theorem~3]{WangGuoImaginarity},
let $A_1,\ldots,A_m$ be density matrices in $M_d(\C)$, that is,
positive semidefinite Hermitian matrices of trace one. Their
Bargmann invariants are the trace words
\[
 \Delta_{r_1\cdots r_k}=\tr(A_{r_1}\cdots A_{r_k}),
 \qquad 1\leq r_j\leq m ,
\]
with repetitions allowed. Call the family \emph{simultaneously
realifiable} if there is one unitary $V$ for which every
$V^\dagger A_r V$ is real. This implies reality of all $\Delta_w$.
Let $L_{d,m}$ be the least uniform length through which reality of
all $\Delta_w$ implies simultaneous realifiability, with value
$\infty$ if there is no such length. Write $L^{\mathrm{nd}}_{d,m}$
for the same question restricted to families for which
\begin{equation}
 H=\sum_{r=1}^m t_r A_r,\qquad t_r\in\R,\qquad
 H\ \text{has distinct eigenvalues}
 \label{eq:wg-simple-span}
\end{equation}
for some choice of the $t_r$. The individual $A_r$ can have
repeated eigenvalues. We consider $d\geq3$ and $m\geq2$ throughout
this comparison. Wang and Guo give the general bounds
$2d\leq L^{\mathrm{nd}}_{d,m}\leq d^2$,
as well as sharper estimates in small dimensions.

\Needspace{12\baselineskip}
Wang and Guo give the values at three and
four and the labelled-cycle criterion
\cite[Tables~I--II and Supplement, Lemma~13]{WangGuoImaginarity}.
We prove the general formula by a rank-two construction and two
upper bounds, one by interpolation and one by cyclic subspaces.
\begin{theorem}[Exact length under spectral nondegeneracy]
\label{thm:wg-bounds}
For every $d\geq3$ and $m\geq2$,
\begin{equation}
 \boxed{\quad L^{\mathrm{nd}}_{d,m}=3d-3 .\quad}
 \label{eq:wg-bounds}
\end{equation}
Positive definite densities, one with simple spectrum, already
require this length. The upper bound holds for arbitrary Hermitian
letters satisfying \eqref{eq:wg-simple-span}.
\end{theorem}

\begin{proof}[Lower bound by rank-two compression]
\emph{Step 1. Trace identity.}
Let $H$ be Hermitian, $W\in M_{d,2}(\C)$ and $B=WW^\dagger$.
Set $M_a=W^\dagger H^a W$ for $a\geq0$. Cyclically rotate any
word containing $k\geq1$ copies of $B$ so that it ends in $B$.
Inserting $WW^\dagger$ and moving the last $W^\dagger$ to the
front gives
\begin{equation}
 \tr_d(H^{a_1}B\cdots H^{a_k}B)=\tr_2(M_{a_1}\cdots M_{a_k}),
 \qquad |w|=\sum_{j=1}^k(a_j+1).
 \label{eq:wg-compression}
\end{equation}
Here $\tr_j$ is the ordinary trace in dimension $j$. The gaps
$a_j$ count successive copies of $H$ and can be zero. Pure powers
of $H$ have real trace.

Each $M_a$ is Hermitian. Any two Hermitian matrices of size two
can be made real together by diagonalizing one and choosing a
relative phase to make the off-diagonal entry of the other real.
All scalar moments remain real in this basis. Thus a nonreal trace
requires at least three \emph{distinct} exponents whose moments
are nonscalar, regardless of repetitions or the order of the gaps.

\emph{Step 2. The first example.}
Take
\[
 H=\diag(-2,-1,0,1,2),\qquad
 W=\begin{pmatrix}
 (1-2\mathrm i)/\sqrt{24}&1/\sqrt{24}\\
 1/\sqrt6&(-1-\mathrm i)/\sqrt6\\
 1/2&1/2\\
 1/\sqrt6&(-1+\mathrm i)/\sqrt6\\
 (1+2\mathrm i)/\sqrt{24}&1/\sqrt{24}
 \end{pmatrix}.
\]
Using the Pauli matrices
\[
 \sigma_1=\begin{pmatrix}0&1\\1&0\end{pmatrix},\qquad
 \sigma_2=\begin{pmatrix}0&-\mathrm i\\\mathrm i&0\end{pmatrix},\qquad
 \sigma_3=\begin{pmatrix}1&0\\0&-1\end{pmatrix},
\]
we obtain
\[
 \begin{gathered}
 M_0=I_2,\qquad M_1=0,\qquad M_2=\tfrac32 I_2+\tfrac12\sigma_3,\\
 M_3=\sigma_2,\qquad M_4=\tfrac92 I_2+\sigma_1+\tfrac52\sigma_3 .
 \end{gathered}
\]
Indeed, the rows at $\pm2$, those at $\pm1$ and the row at zero
contribute scalar weights $1/4,1/2,1/4$ in total, respectively.
Thus the scalar parts of $M_2,M_4$ are $4/4+1/2$ and $16/4+1/2$.
The row calculation in Step~3 gives the traceless parts.
In particular $W^\dagger W=I_2$, so $B$ is a rank-two orthogonal
projection. The first three gaps with nonscalar moments are $2,3,4$.
By \eqref{eq:wg-compression} every word of length below
$(2+1)+(3+1)+(4+1)=12$ has real trace. At length twelve,
\begin{equation}
 \operatorname{Im}\tr_5(H^2BH^3BH^4B)
 =\operatorname{Im}\tr_2(M_2M_3M_4)=-1 .
 \label{eq:wg-five}
\end{equation}
Terms with a scalar factor have real trace. For the others,
$\sigma_3\sigma_2\sigma_1=-\mathrm i I_2$ and
$\tr(\sigma_3\sigma_2\sigma_3)=0$. The corresponding positive
definite densities are
\[
 \rho=(H+3I_5)/15,\qquad \eta=(B+I_5)/7,\qquad
 \operatorname{Im}\tr(\rho^2\eta\rho^3\eta\rho^4\eta)
 =-\frac{1}{15^9\,7^3}.
\]
Indeed, every term involving an identity in the expansion has
length less than twelve and hence real trace.

\emph{Step 3. Delaying the first three nonscalar moments.}
For arbitrary $d\geq3$ choose distinct real nodes $x_1,\ldots,x_d$.
Define
\[
 H=\diag(x_1,\ldots,x_d),\qquad
 p_i=\prod_{j\ne i}(x_i-x_j),\qquad
 c_a=\sum_{i=1}^d\frac{x_i^a}{p_i}\quad(a\geq0).
\]
For $0\leq a\leq d-1$, compare the coefficients of $t^{d-1}$ in
\[
 t^a=\sum_{i=1}^d \frac{x_i^a}{p_i}\prod_{j\ne i}(t-x_j).
 \qquad\text{Thus}\qquad c_0=\cdots=c_{d-2}=0,\quad c_{d-1}=1 .
\]
To retain these signed sums in a positive semidefinite matrix,
choose the $i$th row of $W$ to be
\begin{equation}
 w_i=\frac{1}{\sqrt{|p_i|}}
 \begin{cases}
 (1+\mathrm i x_i,\ 1),& p_i>0,\\
 (1,\ -1+\mathrm i x_i),& p_i<0 .
 \end{cases}
 \label{eq:wg-rows}
\end{equation}
The two diagonal entries of $|p_i|w_i^\dagger w_i$ are
$1+x_i^2,1$ in the first case and $1,1+x_i^2$ in the second.
The upper right entry is $\operatorname{sgn}(p_i)(1-\mathrm i x_i)$.
Hence
\[
 w_i^\dagger w_i=\frac{2+x_i^2}{2|p_i|}I_2+
       \frac{2\sigma_1+2x_i\sigma_2+x_i^2\sigma_3}{2p_i}.
\]
Only the traceless part carries the alternating sign. Summing
$x_i^a w_i^\dagger w_i$ gives, with $v\cdot\sigma=\sum_{j=1}^3v_j\sigma_j$,
\begin{equation}
 M_a=s_a I_2+v_a\cdot\sigma,\qquad
 s_a=\frac12\sum_i\frac{(2+x_i^2)x_i^a}{|p_i|},\qquad
 v_a=(c_a,c_{a+1},c_{a+2}/2).
 \label{eq:wg-moments}
\end{equation}
Thus $M_a$ is scalar for $0\leq a<d-3$. For $d\geq4$,
$W^\dagger W=s_0 I_2$ and $B/s_0$ is a rank-two projection.
At $d=3$ the scalar range is empty and \eqref{eq:wg-compression}
still holds. The next three vectors satisfy
\[
 F=\begin{pmatrix}v_{d-3}\\ v_{d-2}\\ v_{d-1}\end{pmatrix}
   =\begin{pmatrix}
     0&0&1/2\\
     0&1&c_d/2\\
     1&c_d&c_{d+1}/2
    \end{pmatrix},\qquad \det F=-1/2 .
\]
Their independence also forces $\operatorname{rank}W=2$ at
$d=3$, since rank one would make all the $M_a$ proportional.

\emph{Step 4. The first nonreal word.}
The three distinct gaps in Step~1 cost at least
$(d-2)+(d-1)+d=3d-3$ letters. To attain that length use
\[
 (u\cdot\sigma)(v\cdot\sigma)
 =(u\cdot v)I_2+\mathrm i(u\times v)\cdot\sigma .
\]
On multiplying by $w\cdot\sigma$ and taking the trace, the
imaginary part is $2(u\times v)\cdot w$. Each term with a scalar
factor contributes a real trace. Consequently
\begin{equation}
 \boxed{\ \operatorname{Im}\tr(H^{d-3}B H^{d-2}B H^{d-1}B)
       =2\det F=-1 .\ }
 \label{eq:wg-sharp}
\end{equation}
At this length the only possible gaps are the six permutations
of $d-3,d-2,d-1$. All six work, with the sign determined by the
permutation.

\emph{Step 5. Density matrices and additional letters.}
For any Hermitian $X,B$ choose $a>-\min\spec X$ and
$b>-\min\spec B$ and set
\begin{equation}
 \rho=\frac{X+aI}{\tr(X+aI)},\qquad
 \eta=\frac{B+bI}{\tr(B+bI)} .
 \label{eq:wg-normalization}
\end{equation}
Both matrices are positive definite. The substitutions and their
inverses are real affine, so expansion preserves reality of all
traces through any fixed length in both directions. With $X=H$
the first density has simple spectrum. Only the full-length term
contributes to the imaginary part in \eqref{eq:wg-sharp}, giving
\[
 \operatorname{Im}\tr(\rho^{d-3}\eta\rho^{d-2}\eta\rho^{d-1}\eta)
 =-\frac{1}{\bigl(\tr(H+aI)\bigr)^{3d-6}\bigl(\tr(B+bI)\bigr)^3}.
\]
This excludes simultaneous realification by unitary invariance of
trace. For $m>2$, keep these two states and adjoin $m-2$ states
$t\rho+(1-t)\eta$ with distinct $0<t<1$. Multilinearity preserves
reality of every shorter trace and the original word survives.
This proves $L_{d,m}\geq L^{\mathrm{nd}}_{d,m}\geq3d-3$.
\end{proof}

\Needspace{13\baselineskip}
\paragraph{Explicit witnesses in dimensions five, six and seven.}
In \eqref{eq:wg-rows} take $x_i=i-1-\lfloor d/2\rfloor$.
Since $x_i-x_j=i-j$, we have
$p_i=(-1)^{d-i}(i-1)!(d-i)!$. The following data specify all
entries of $H,B$ and the two positive definite densities
\[
 \rho=(H+(\lfloor d/2\rfloor+1)I)/Z_H,\qquad
 \eta=(B+I)/Z_B,\qquad
 Z_H=d(d+1)/2,\quad Z_B=d+2s_0 .
\]
Here $H+(\lfloor d/2\rfloor+1)I=\diag(1,\ldots,d)$ and
$\tr B=\tr M_0=2s_0$ by \eqref{eq:wg-moments}.
\begin{center}
\small
\begin{tabular}{@{}cccccc@{}}
\toprule
$d$ & $(x_1,\ldots,x_d)$ & $(a_1,a_2,a_3)$ & $Z_H$ & $Z_B$ & First length\\
\midrule
$5$ & $(-2,-1,0,1,2)$ & $(2,3,4)$ & $15$ & $7$ & $12$\\
$6$ & $(-3,-2,-1,0,1,2)$ & $(3,4,5)$ & $21$ & $104/15$ & $15$\\
$7$ & $(-3,-2,-1,0,1,2,3)$ & $(4,5,6)$ & $28$ & $329/45$ & $18$\\
\bottomrule
\end{tabular}
\end{center}
Read each row as $H^{a_1}B H^{a_2}B H^{a_3}B$ or its normalized
version. The imaginary parts are $-1$ and $-Z_H^{-(3d-6)}Z_B^{-3}$,
respectively. As an arithmetic check, $(d-1)!\,M_a$ has Gaussian
integer entries by the factorial formula for $p_i$. The gaps
$a_j+1$ form an ordered composition of the word length. For a
cutoff $L$ there are $\sum_{r=1}^{L-1}2^{r-1}=2^{L-1}-1$ shorter
nonempty tuples. Using exact arithmetic, \texttt{anc/wang\_guo\_checks.py}
verifies that all $2\,047$, $16\,383$ and $131\,071$ shorter tuples,
respectively, have real traces. At each cutoff only the six predicted
permutations have nonreal traces. The lower bound is independent of this check.

\begin{proof}[Upper bound by labelled cycles]
\emph{Step 1. The labelled graph.}
Return to the family $A_1,\ldots,A_m$ in \eqref{eq:wg-simple-span}.
Work in an orthonormal eigenbasis of $H$ with eigenvalues
$h_1,\ldots,h_d$. Between distinct vertices $i,j$ put one edge
labelled $r$ for every nonzero entry $(A_r)_{ij}$. Traversing this
edge from $i$ to $j$ gives the weight $(A_r)_{ij}$, and reversing it
conjugates the weight. Diagonal entries are real and may be treated
as loops when expanding a trace. The weight of a walk is the product
of its successive weights.

We recall the phase argument of
\cite[Supplement, Lemma~13, Eq.~(67)]{WangGuoImaginarity}.
If every closed walk has real weight, choose a spanning tree in
each component and fix one phase at its root. Proceeding away from
the root, choose each new vertex phase so that the corresponding
tree entry becomes positive real. This is conjugation of the family
by one diagonal unitary. The vertex phases cancel along a closed
walk. Each remaining edge closes a walk with the tree path between
its ends, so its transformed entry is real. This includes another
label on a tree edge. Conversely, if all letters are real in some
orthonormal basis, then so is $H$. A real orthogonal change of
basis diagonalizes this real symmetric $H$ while retaining reality.
With the eigenvalues in the chosen order, simplicity leaves only
vertex phases. Hence every closed product in the original eigenbasis
is real.

\emph{Step 2. Geometry of a shortest nonreal product.}
If the family cannot be made real, take a shortest closed walk
with nonreal weight. Let its length be $g$, its vertices in order
$i_1,\ldots,i_g,i_1$, and its labels $r_1,\ldots,r_g$. We have
$g\geq2$. A repeated vertex other than the final return would
split the product into two shorter real products. Thus this walk
is a simple cycle, allowing a pair of parallel edges when $g=2$.

Suppose $g\geq3$. Distances on \emph{every} such length-$g$ cycle
agree with distances in the underlying simple graph. Indeed, let
the two oriented arcs from $u$ to $v$ and back have weights $z_1,z_2$.
A path from $u$ to $v$ shorter than both arcs, with nonzero weight $z$,
would give two shorter closed walks with real weights $z_1z^*$ and
$zz_2$. Their product $|z|^2z_1z_2$ is nonreal, a contradiction.
In particular the cycle has no chord.

\emph{Step 3. Selecting the product.}
For real polynomials $p_1,\ldots,p_g$ consider
\begin{align}
 F&=\tr\!\left(p_1(H)A_{r_1}\cdots p_g(H)A_{r_g}\right)\notag\\
  &=\sum_{j_1,\ldots,j_g}
    \prod_{a=1}^g p_a(h_{j_a})(A_{r_a})_{j_a j_{a+1}},
       \qquad j_{g+1}=j_1 .
 \label{eq:wg-filter}
\end{align}
Only nonreal walk products can contribute to
$\operatorname{Im}F$. Select $i_1$ among all vertices by the
Lagrange polynomial
\[
 p_1(t)=\prod_{v\ne i_1}\frac{t-h_v}{h_{i_1}-h_v}.
\]
Write $N(i_1)$ for its distinct neighbors, omitting loops. Select
$i_2$ in $N(i_1)$ by
\[
 p_2(t)=\prod_{v\in N(i_1)\setminus\{i_2\}}
              \frac{t-h_v}{h_{i_2}-h_v}.
\]
A loop at $i_1$ cannot belong to a shortest nonreal product.
If $g=2$, these two choices already leave precisely the required
nonreal term because both labels are fixed. Its length after
expansion is bounded by $2+(d-1)+(d-2)=2d-1$.

For $g\geq3$, the absence of chords gives
$|N(i_1)|\leq 2+d-g$ and $\deg p_2\leq d-g+1$. The ordered pair
of distances from $i_1,i_2$ determines each position on an
isometric cycle starting with that edge. At distance $k\geq1$
from $i_1$, the position towards $i_2$ has second distance $k-1$.
The position in the other direction has second distance
$\min(k+1,g-k-1)>k-1$ whenever the two positions differ. For even
$g$ the antipodal position occurs just once.

For $3\leq a\leq g$, let $C_a$ consist of all vertices in this
component with the distance pair of $i_a$. These sets are disjoint
and omit $i_1,i_2$. Set
\[
 p_a(t)=\prod_{v\in C_a\setminus\{i_a\}}
                 \frac{t-h_v}{h_{i_a}-h_v}.
\]
Every nonreal term still contributing after the first two selections
must visit a vertex of $C_a$ at position $a$. The remaining selections
therefore leave exactly the chosen product in the imaginary part of
\eqref{eq:wg-filter}. All its polynomial factors are one, so
$\operatorname{Im}F\ne0$.

\emph{Step 4. Counting letters.}
Since $\sum_{a=3}^g |C_a|\leq d-2$, the total degree of the last
$g-2$ polynomials is at most $d-g$. Expanding $H$ by
\eqref{eq:wg-simple-span} expresses $F$ as a real linear combination
of trace words of length at most
\begin{equation}
 g+\sum_{a=1}^g\deg p_a
 \ \leq\ g+(d-1)+(d-g+1)+(d-g)
 \ =\ 3d-g\ \leq\ 3d-3 .
 \label{eq:wg-cycle-bound}
\end{equation}
The two-edge bound $2d-1$ is also at most $3d-3$.
At least one word has nonreal trace. This proves the upper bound.
\end{proof}

\begin{proof}[Upper bound by cyclic subspaces]
We first use just one simple eigenvalue $\lambda$ of a Hermitian
linear combination $H$ with $s$ distinct eigenvalues. For a
corresponding unit eigenvector $e$, the rank-one projector is
\[
 ee^\dagger=\prod_{\mu\in\spec H\setminus\{\lambda\}}
             \frac{H-\mu I}{\lambda-\mu}.
\]
If traces are real through $3d-3$, then for each word $w$ of
length at most $2d-2$,
\begin{equation}
 e^\dagger w e=\tr(ee^\dagger w)\in\R,
 \qquad (s-1)+(2d-2)\leq3d-3 .
 \label{eq:wg-cyclic}
\end{equation}
Let $E$ be the span of all $we$, including the empty word.
The spaces obtained by limiting the word length to $k$ increase
strictly until they reach $E$. Indeed, equality at two consecutive
steps gives invariance under every generator. Thus, taking independent
vectors in order of increasing length, we have a basis
$u_i=w_i e$ of $E$ with $|w_i|\leq i-1$ for $1\leq i\leq\dim E$.

Each $w_i^\dagger$ is a reversed word. By \eqref{eq:wg-cyclic},
the Gram matrix $(u_i^\dagger u_j)$ is real. The entries
$u_i^\dagger A_r u_j$ are real too. For $i=j$ this follows from
Hermiticity, and for $i\ne j$ the required length is at most
$(d-1)+1+(d-2)=2d-2$. Gram--Schmidt therefore uses only real
coefficients and yields an orthonormal basis of $E$ in which all
restrictions are real.

Hermiticity makes $E^\perp$ invariant as well. Every word has real
trace on $E$, so subtraction preserves reality through the original
cutoff on $E^\perp$. Under \eqref{eq:wg-simple-span}, $H$ has simple
spectrum on every nonzero reducing subspace. Repeating the argument
on the complement proves simultaneous realifiability.
\end{proof}

\subsection{Unrestricted pairs through dimension seven}
\label{sec:wg-unrestricted}

If a real linear combination has even one simple eigenvalue, the
cyclic proof removes a nonzero realifiable summand. To dispense
with \eqref{eq:wg-simple-span} we must therefore treat the case
where \emph{every} eigenvalue of \emph{every} real linear
combination is multiple. Through dimension seven the remaining
pencil has at most three distinct eigenvalues at a time. Up to
dimension five, only the first step of the reduction below is needed.

The values at three and four are known.
Compare \cite[Table~I and Supplement, Propositions~8--10]{WangGuoImaginarity}.
The proof treats repeated eigenvalues and possible cancellation
between two three-dimensional blocks.
\begin{theorem}[Exact length for two densities]
\label{thm:wg-pairs}
For $3\leq d\leq7$,
\begin{equation}
 \boxed{\quad L_{d,2}=3d-3 .\quad}
 \qquad L_{5,2}=12,\quad L_{6,2}=15,\quad L_{7,2}=18 .
 \label{eq:wg-pairs}
\end{equation}
The upper bound holds for any two Hermitian matrices of these sizes.
\end{theorem}

\begin{proof}
The lower bound follows by inclusion from \cref{thm:wg-bounds}.
Assume the traces of a Hermitian pair are real through $3d-3$.
Whenever a real linear combination has a simple eigenvalue, apply
\eqref{eq:wg-cyclic} and the argument following it to remove a
nonzero reducing subspace on which both letters are real in
one orthonormal basis.
The traces on the complement are real through the same length by
subtraction. Continue until the space is exhausted or no simple
eigenvalue is available. In the first case we are done. In the
second write $D\leq d$ for the remaining dimension.

\emph{Step 1. A pencil with few distinct eigenvalues.}
Choose a real linear combination $H$ with nonzero coefficient
vector and the largest possible number $s$ of distinct eigenvalues $h_1,\ldots,h_s$ on the remaining
space. Complete it to a pair $H,K$ by an invertible real change of
the two letters. Such changes preserve the reality test at every
length by expansion in both directions. Each eigenvalue has
multiplicity at least two, so $s\leq\lfloor D/2\rfloor\leq3$.
If $s=1$, both letters are scalar. Otherwise write
$V_i=\ker(H-h_i I)$, let $P_i$ be the orthogonal projection onto
$V_i$, and write $K_{ij}=P_iK|_{V_j}$.

For small real $t$, each cluster of eigenvalues of $H+tK$ near
$h_i$ consists of a single value $\lambda_i(t)$ of multiplicity
$\dim V_i$. Indeed the spectral gaps keep the clusters separate,
and a split would contradict maximality of $s$. We claim
\begin{equation}
 K_{ii}=\alpha_i I,\qquad
 \sum_{j\ne i}\frac{K_{ij}K_{ji}}{h_i-h_j}=\beta_i I
 \quad(\alpha_i,\beta_i\in\R).
 \label{eq:wg-block-moments}
\end{equation}
To see this, write $R=V_i^\perp$ and use the blocks relative to
$V_i\oplus R$. The $R$ block of $H+tK-\lambda_i(t)I$ is
invertible for small $t$. Its Schur complement has nullity
$\dim V_i$, hence is the zero matrix. Thus
\[
 (\lambda_i(t)-h_i)I
 =t K_{ii}+t^2 K_{iR}
     \bigl(\lambda_i(t)I-H_{RR}-tK_{RR}\bigr)^{-1}K_{Ri}.
\]
Divide by $t$ and take the limit to get the first scalar identity.
Subtract $t\alpha_i I$, divide by $t^2$ and take the limit again.
The limiting inverse acts by $(h_i-h_j)^{-1}$ on $V_j$, giving
the second identity. For $s=2$, a singular value decomposition of
$K_{12}$ now makes $H,K$ real together. It remains to treat $s=3$,
which requires $D\geq6$.

\emph{Step 2. Decomposition into paths and triangles.}
The classical cubic-pencil theorem of Shapiro~\cite{ShapiroCubic}
gives blocks of size at most three when the minimal polynomial of
the pencil has degree three. For the present realification question
we give a direct argument using \eqref{eq:wg-block-moments}. It
will suffice to make the path blocks real, whatever their lengths.

For fixed $i$, the two positive semidefinite matrices
$M_{ij}=K_{ij}K_{ji}$, $j\ne i$, are affine functions of each
other with nonzero slopes, by \eqref{eq:wg-block-moments}.
Decompose $V_i$ into their joint eigenspaces, one for each pair
of eigenvalues. Regard each resulting space as a vertex of type
$i$. If $M_{ij}$ has eigenvalue $a>0$ on such a space $W$,
$K_{ji}/\sqrt a$ maps it unitarily onto the $a$-eigenspace
of $M_{ji}$ in $V_j$. Indeed $M_{ji}K_{ji}=K_{ji}M_{ij}$,
and the inverse on that eigenspace is $K_{ij}/\sqrt a$.
The affine relation ensures that each of these eigenspaces is
already a whole joint eigenspace. If $a=0$, then $K_{ji}W=0$.

Join the two spaces for each positive $a$. Each vertex has at most
one neighbor of either other type, so the components are isolated
vertices, paths or cycles. The direct sum over a component reduces
both letters. Along a path, transport any orthonormal basis from
one end by the indicated unitary maps. All edge matrices become
positive real multiples of the identity. The diagonal blocks
are real scalars by \eqref{eq:wg-block-moments}.

Every cycle visits the types $1,2,3$ in repeated order, after
choosing the starting point and orientation. In passing from type
$i$ through $j$ to $k$, the squared edge weight changes from $a$
to
\[
 a'=(h_j-h_k)\left(\beta_j-\frac{a}{h_j-h_i}\right).
\]
The product of the three slopes around one passage through the
types is
\[
 \left(-\frac{h_2-h_3}{h_2-h_1}\right)
 \left(-\frac{h_3-h_1}{h_3-h_2}\right)
 \left(-\frac{h_1-h_2}{h_1-h_3}\right)=1.
\]
Thus each three-step passage translates the starting weight by
a fixed real constant. A translation with a periodic point is the
identity. The outgoing weight at type $1$ already specifies its
joint eigenspace, so the cycle closes after three edges.

Transport bases along two edges of each triangle. The third edge
is a positive multiple of a unitary matrix. A common unitary
change of the three transported bases diagonalizes that unitary
and preserves the first two edges. We obtain scalar triangles,
each on a three-dimensional reducing subspace, with
$H=\diag(h_1,h_2,h_3)$ and $K$ having diagonal
$(\alpha_1,\alpha_2,\alpha_3)$. There are at most two such
triangles since $D\leq7$.

\emph{Step 3. Detecting cancellation between triangles.}
Each $P_i$ is a polynomial in $H$ of degree two. On a scalar
triangle write $z=K_{12}K_{23}K_{31}$ for the oriented product
and $a=|K_{12}|^2$. Consider
\begin{align*}
 &\tr(P_1KP_2KP_3K),\\
 &\tr(P_1KP_2KP_1KP_2KP_3K).
\end{align*}
They have lengths at most $9$ and $15$ after expansion, both
within $3d-3$ since $d\geq D\geq6$. The path and isolated blocks
contribute real terms. On a scalar triangle the two traces give
$z$ and $az$. Thus, with the sum over the scalar triangles,
\begin{equation}
 \sum_\ell \operatorname{Im} z_\ell=0,\qquad
 \sum_\ell a_\ell\operatorname{Im} z_\ell=0 .
 \label{eq:wg-two-triangles}
\end{equation}
For one triangle, or two with $a_1\ne a_2$, each product is real.
Phases making the first two edges positive then make the last
edge real as well.

Suppose two triangles have $a_1=a_2$. By the affine relations in
\eqref{eq:wg-block-moments}, the other two edge magnitudes also
agree. Write their restrictions as $(H_0,K_1)$ and $(H_0,K_2)$.
For sufficiently small $t$, each $H_0+tK_\ell$ has one eigenvalue
near each $h_i$. By Step~1 each cluster of the full pencil has
just one value, so the two triples of eigenvalues agree. Comparing
coefficients of $t^3$ in their traces of cubes yields
$\tr K_1^3=\tr K_2^3$. On either triangle,
\[
 \tr K_\ell^3
 =\sum_i\alpha_i^3+
     3\sum_{i<j}(\alpha_i+\alpha_j)|(K_\ell)_{ij}|^2
     +6\operatorname{Re}z_\ell .
\]
The real parts therefore agree. By \eqref{eq:wg-two-triangles},
$z_2=z_1^*$. Making edges $12$ and $23$ positive on both triangles
gives $K_2=K_1^*$. Their direct sum is simultaneously realifiable.
Indeed for any matrix $M$ of size three,
\[
 U=\frac1{\sqrt2}
 \begin{pmatrix}I&\mathrm i I\\ I&-\mathrm i I\end{pmatrix},
 \qquad
 U^\dagger(M\oplus M^*)U=
 \begin{pmatrix}
  \operatorname{Re}M&-\operatorname{Im}M\\
  \operatorname{Im}M&\operatorname{Re}M
 \end{pmatrix}.
\]
Apply this to $H_0$ and $K_1$. Combining the reducing subspaces
and undoing the real change of letters completes the proof.
\end{proof}

\subsection{Unrestricted triples through dimension five}

For three letters a two-eigenspace decomposition leaves two
off-diagonal blocks to be made real in the same bases. The
maximality argument for the pencil applies to every linear
combination of the two remaining letters. One more trace fixes
the relative phase information.

The value at three is known. The argument
below settles the intervals at four and five in
\cite[Table~I and Supplement, Propositions~8, 11 and~12]{WangGuoImaginarity}.
\begin{theorem}[Exact length for three densities]
\label{thm:wg-triples}
For $3\leq d\leq5$,
\begin{equation}
 \boxed{\quad L_{d,3}=3d-3 .\quad}
 \qquad L_{3,3}=6,\quad L_{4,3}=9,\quad L_{5,3}=12 .
 \label{eq:wg-triples}
\end{equation}
The upper bound holds for any three Hermitian matrices of these sizes.
\end{theorem}

\begin{proof}
The lower bound comes from \cref{thm:wg-bounds}, for example by
adjoining $(\rho+\eta)/2$ to its two states. Suppose all traces of
a Hermitian triple are real through $3d-3$.

\emph{Step 1. The remaining eigenspaces.}
Apply \eqref{eq:wg-cyclic} successively whenever a real linear
combination on the current space has a simple eigenvalue. This
argument works for any number of letters and preserves reality
of all traces through the same cutoff on the complement by subtraction. If a space
of dimension $D>0$ remains, choose $H$ on it with the maximum
number $s$ of distinct eigenvalues. Since $s\leq\lfloor D/2\rfloor
\leq2$, either all three letters are scalar or $s=2$. In the
second case extend the coefficient vector of $H$ to an invertible
real change of letters $H,K,L$. This is possible even if the
original matrices are linearly dependent. Write $P_1,P_2$ for
the spectral projections of $H$ and $V_i=\operatorname{ran}P_i$, with $H|_{V_i}=h_i I$.

\emph{Step 2. Two off-diagonal blocks.}
Put $A=K_{12}$ and $B=L_{12}$ as maps from $V_2$ to $V_1$.
For every $N=uK+vL$ with real $u,v$, the clusters of $H+tN$
cannot split for small $t$. Applying the Schur complement proof
of \eqref{eq:wg-block-moments} to this $N$ shows that its diagonal
blocks are scalar and that, for $C=uA+vB$,
\[
 CC^\dagger=\gamma I_{V_1},\qquad
 C^\dagger C=\delta I_{V_2},\qquad \gamma,\delta\geq0.
\]
If $C\ne0$, both scalars are positive, so $C$ is surjective and
injective. The dimensions must agree, and the scalars then agree
by taking traces. Thus unequal dimensions force $A=B=0$.
In equal dimensions both spaces have dimension two since their
dimensions are at least two and $D\leq5$. If either block is zero,
a singular value decomposition makes the other real, while the
diagonal blocks stay real scalars.

\emph{Step 3. A common real basis.}
Suppose both blocks are nonzero. They are positive multiples of
unitaries. Choose bases so that $A=aI_2$ and $B=bV$ for $a,b>0$
and a unitary $V$. The scalar identity for $C=A+B$ gives
\[
 (A+B)(A+B)^\dagger=(a^2+b^2)I_2+ab(V+V^\dagger),
 \qquad V+V^\dagger=2cI_2,\quad c\in\R .
\]
Consequently the two eigenvalues of $V$ have the same real part
$c$. Each $P_i=(H-h_j I)/(h_i-h_j)$ for $j\ne i$ has degree one
in $H$. The trace test through length four therefore gives
\[
 \tr(P_1 K P_2 L)=\tr(AB^\dagger)=ab\,\tr V^\dagger\in\R .
\]
The imaginary parts of the eigenvalues sum to zero. Together with
the common real part this gives $c+\mathrm i t,c-\mathrm i t$ for
some real $t$ with $c^2+t^2=1$, including $t=0$. The real rotation
\[
 R=\begin{pmatrix}c&-t\\t&c\end{pmatrix}
\]
has the same eigenvalues. Both $R$ and $V$ are normal, so some
unitary $Q$ satisfies $Q^\dagger VQ=R$. Use $Q$ in both spaces.
Then $A$ stays $aI_2$, $B$ becomes $bR$, and all diagonal blocks
stay real. Undo the real change of letters and combine with the
previously removed summands.
\end{proof}

\subsection{The parity cutoff and the realification lengths}

\paragraph{Comparison with the parity cutoff.}
For $d\geq3$, choose a sharp real pair $X,Y$ of size $d$ from
\cref{thm:odd-exact}, with $X$ symmetric and simple and
$Y^{\mathsf T}=-Y$. Put $B=\mathrm iY$, which is Hermitian.
If a word $w$ contains $k$ occurrences of its second letter, then
\[
       \tr w(X,B)=\mathrm i^k\tr w(X,Y).
\]
The trace on the right before multiplication by $\mathrm i^k$ is
real. Each transposed $Y$ can be replaced by $-Y$. Consequently the
first nonreal trace for $X,B$ occurs exactly at length $L_{\rm odd}(d)$.
Normalization by \eqref{eq:wg-normalization} preserves this
threshold. The skew construction gives lengths $10,13,15$ at
$d=5,6,7$, respectively, whereas the rank-two construction needs
$12,15,18$. The following two integer examples illustrate
the shorter lengths under the skew restriction.

For a small integer example at $d=6$, take
\[
 \begin{gathered}
 D=\diag(1,2,3),\quad B_0=D\oplus(-D),\quad
 J=\begin{pmatrix}0&-I_3\\ I_3&0\end{pmatrix},\\
 u=(1,1,1,-2,1,0)^{\mathsf T},\quad v=Ju,\quad
 X=17B_0+uu^{\mathsf T}+vv^{\mathsf T},\quad Y=J .
 \end{gathered}
\]
The update has norm eight since $u,v$ are orthogonal of squared
norm eight. The gaps of $17B_0$ are at least seventeen, so $X$ is
simple. To check the first nonzero trace, apply the gap calculation
of \cref{prop:odd-even-example} to $X/17$ with
$\varepsilon=1/17$ and complex vector
$z=(1-2\mathrm i,1+\mathrm i,1)^{\mathsf T}$. The real form of
$zz^\dagger$ is $uu^{\mathsf T}+vv^{\mathsf T}$. This time
\[
 b_a=\sum_{j=1}^{3} j^{2a+1}(z_j^*)^2,\qquad
 b_0=0,\quad b_1=24-12\mathrm i,\quad b_2=240-60\mathrm i .
\]
Thus two distinct nonvanishing odd gaps require at least
$3+5+2=10$ copies of $X$. At least three skew letters are needed.
The basic trace in \eqref{eq:odd-gap-trace} now equals
$2\operatorname{Re}(\mathrm i b_1 b_2^*)=2880$. Passing from $J$
to $J^3$ negates it. The sign sum $-4$ in the calculation of
\eqref{eq:odd-even-shortest} is unchanged. Restoring the ten
factors of seventeen gives
\[
 \tr(XYX^4YX^5Y)=17^{10}(-4)(-2880)/17^2
               =11520\cdot17^8 .
\]
At seven, \cref{ex:odd-seven} gives
$\tr(X^2YX^4YX^6Y)=4320$ and proves vanishing through fourteen.
For either example use \eqref{eq:wg-normalization} with
$B=\mathrm iY$. Since all shorter traces are real after
the replacement $Y\mapsto\mathrm iY$, only the top-length term
contributes to the imaginary part of each normalized witness word.
It is the displayed real trace multiplied by $-1$ and divided by
the product of the positive normalization factors, one per letter.

\Needspace{17\baselineskip}
\paragraph{Comparison with Wang and Guo.}\label{sec:wg-intervals}
For $d\geq3$ the table compares version~1 of
\cite[Tables~I--II]{WangGuoImaginarity} with
\cref{thm:wg-bounds,thm:wg-pairs,thm:wg-triples}. Intervals give
the earlier lower and upper bounds. The first pair of columns
assumes \eqref{eq:wg-simple-span} and allows every $m\geq2$.
The other columns impose no spectral hypothesis.
\begin{center}
\small
\begin{tabular}{@{}ccccccc@{}}
\toprule
 &\multicolumn{2}{c}{$L^{\mathrm{nd}}_{d,m}$}
 &\multicolumn{2}{c}{$L_{d,2}$}
 &\multicolumn{2}{c}{$L_{d,3}$}\\
\cmidrule(lr){2-3}\cmidrule(lr){4-5}\cmidrule(l){6-7}
$d$ & Wang--Guo & Here & Wang--Guo & Here & Wang--Guo & Here\\
\midrule
$3$ & $6$ & $6$ & $6$ & $6$ & $6$ & $6$\\
$4$ & $9$ & $9$ & $9$ & $9$ & $[9,10]$ & $9$\\
$5$ & $[10,15]$ & $12$ & $[10,15]$ & $12$ & $[10,18]$ & $12$\\
$6$ & $[12,22]$ & $15$ & $[12,22]$ & $15$ & $\infty$ & $\infty$\\
$7$ & $[14,26]$ & $18$ & $[14,26]$ & $18$ & $\infty$ & $\infty$\\
$\geq8$ & $[2d,d^2]$ & $3d-3$ & $\infty$ & $\infty$ & $\infty$ & $\infty$\\
\bottomrule
\end{tabular}
\end{center}
For unrestricted families with $m\geq4$, $L_{3,m}=6$ and
$L_{d,m}=\infty$ for every $d\geq4$. The value at three also
follows from the cyclic reduction, since any residual space of
dimension at most three admits only scalar letters. All infinite
entries use \cite[Supplement, Propositions~13--15]{WangGuoImaginarity}.
In these cases some families have real traces at \emph{every}
length but lack a simultaneous real form. Thus the distinction
between finite and infinite cases can persist for full-rank
states. Indeed, adding a positive scalar multiple of the identity to
each state and renormalizing preserves both the reality of all trace
words and the existence of a common real basis, by the two-way
affine substitution in \eqref{eq:wg-normalization}.

\section{Sharp lengths in Specht's criterion through dimension seven}
\label{sec:specht-exact}

The reality of all word traces of a Hermitian pair compares that
pair with its entrywise conjugate. We now allow the second pair to
be arbitrary. The same rank-two example gives a lower bound, but
the upper bound must identify the two unitary orbits even when
neither pair admits a real basis.

Specht's criterion \cite{Specht1940} characterizes unitary similarity
by equality of all word traces. Following
\cite[Definition~1.1]{SprungTerseness}, write $\tau(d)$ for the least
$L$ such that, for all $T,\widetilde T\in M_d(\C)$,
\begin{equation}
 \tr w(T,T^\dagger)=\tr w(\widetilde T,\widetilde T^\dagger)
 \quad (|w|\leq L)
 \quad\Longrightarrow\quad \widetilde T=U^\dagger T U
 \ \text{for some unitary }U.
 \label{eq:specht-cutoff}
\end{equation}
Here $w$ runs over all words in the two letters. Each occurrence
counts once. The number of words
in a sufficient list is a different quantity. Finiteness in every
dimension also follows from the paired-span argument in
\cref{prop:new-word-tests}.

The size-three equality follows from the
classical tests \cite{PearcyThree,SibirskiiThree} and the example
in \cite[p.~294]{SibirskiiThree}. For the status of the other
equalities and the general lower bound see \cref{sec:specht-priority}.
\begin{theorem}[Sharp cutoff for unitary similarity]
\label{thm:specht-exact}
For every $d\geq3$, $\tau(d)\geq3d-3$. The first disagreement can
occur at this length already for $T$ and $T^{\mathsf T}$ with
simple Hermitian part. For unrestricted inputs,
\begin{equation}
 \boxed{\ \tau(d)=3d-3\quad(3\leq d\leq7).\ }
 \qquad
 \begin{array}{c|ccccc}
 d&3&4&5&6&7\\ \hline
 \tau(d)&6&9&12&15&18
 \end{array}
 \label{eq:specht-exact}
\end{equation}
\end{theorem}

\begin{proof}
\emph{Change of letters.}
In this proof $H,K$ denote the two Hermitian letters
\[
 H=\tfrac12(T+T^\dagger),\qquad K=\tfrac1{2\mathrm i}(T-T^\dagger),
 \qquad T=H+\mathrm iK,\qquad T^\dagger=H-\mathrm iK .
\]
Use the same convention for the tilded input. In each direction a
word of length $j$ becomes a linear combination of words of length
$j$, with identical coefficients for both inputs. The lists agree
through precisely the same lengths in either alphabet. A unitary
intertwining the original matrices also intertwines their adjoints,
so the desired conclusion is simultaneous unitary equivalence of
the Hermitian pairs. We can further apply any common invertible
real linear change to the two Hermitian letters.

\medskip
\noindent\textbf{Step 1. A separating word in every dimension.}
For $d\geq3$ set
\[
 x_i=i-1-\lfloor d/2\rfloor,\qquad H=\diag(x_1,\ldots,x_d),
 \qquad K=WW^\dagger,\qquad T=H+\mathrm iK,
\]
where $W$ has the rows in \eqref{eq:wg-rows}. Write
$a=d-3$, $b=d-2$, $c=d-1$ and $L=3d-3$.
We recall two features of the construction in \cref{thm:wg-bounds}.
By \eqref{eq:wg-compression}, the trace of a word with $r>0$
copies of $K$ is the trace of a product of $r$ matrices
$M_j=W^\dagger H^jW$. The indices $j$ are the successive cyclic
gaps between copies of $K$, each costing $j+1$ letters.
By \eqref{eq:wg-moments}, $M_j$ is scalar for $j<a$.
At most two distinct nonscalar $M_j$ give a real trace, since two
Hermitian $2\times2$ matrices can be made real simultaneously by
diagonalizing one and adjusting a phase in the other.
Thus a nonreal trace costs at least
\[
 (a+1)+(b+1)+(c+1)=L.
\]
At equality it has exactly three copies of $K$, with gaps $a,b,c$
in some order. A fourth copy would cost at least one extra letter.
Pure powers of $H$ have real trace. For the indicated order the
determinant $-1/2$ in the moment calculation gives
\[
 \operatorname{Im}\tr(H^aKH^bKH^cK)=-1
\]
by \eqref{eq:wg-sharp}, including the zero gap $a=0$ when $d=3$.

Take $\widetilde T=T^{\mathsf T}$. Its Hermitian letters are
$H^{\mathsf T}=H^*$ and $K^{\mathsf T}=K^*$.
The Hermitian word traces are therefore conjugate term by term,
so the Specht lists agree through $L-1$. In the original alphabet
one can exhibit a single separating word. Put
$w_d(X,Y)=X^aYX^bYX^cY$. Then
\begin{equation}
 \boxed{\ \tr w_d(T,T^\dagger)
 -\tr w_d\bigl(T^{\mathsf T},(T^{\mathsf T})^\dagger\bigr)=16.\ }
 \label{eq:specht-sixteen}
\end{equation}
Indeed, replace each $T^\dagger$ by $T-2\mathrm iK$ and use the
transposed substitution in the second trace. Transposing both
letters reverses a traced word. Every term with at most two explicit
copies of $K$ agrees with its reversal up to cyclic rotation, as
one sees from $T^pKT^qK$ in the two-copy case. These terms cancel.
The remaining difference is $(-2\mathrm i)^3$ times the difference
for $T^aKT^bKT^cK$ and its transposed letters. Expand the powers
of $T=H+\mathrm iK$. Any additional $K$ gives a Hermitian word
with at least four copies of $K$ at length $L$. Its trace is real
by the gap count, and its coefficient is unchanged by transposition.
Only $H^aKH^bKH^cK$ contributes, giving
$(-2\mathrm i)^3(-2\mathrm i)=16$. This proves the lower bound.

\medskip
\noindent\textbf{Step 2. Matching and removing a cyclic summand.}
Now assume equality through $L=3d-3$ for two arbitrary inputs.
The following reduction works in every $d\geq3$. At each stage
the remaining pairs have a common dimension $D\leq d$ and matching
trace lists through the original $L$. We reuse $H,K$ for their
restrictions. For every real $u,v$ the two matrices
$uH+vK$ and $u\widetilde H+v\widetilde K$ have the same spectrum
with multiplicities. Indeed, expansion gives equality of their first
$D$ power sums and Newton's identities give their characteristic
polynomials. If $D=1$, the two length-one traces finish the comparison.

Suppose some real combination has a simple eigenvalue $\lambda$.
Choose this combination as $H$ and complete the change of letters.
If $H$ has $s$ distinct eigenvalues, the common polynomial
\[
 p(x)=\prod_{\mu\in\spec H,\ \mu\ne\lambda}
          \frac{x-\mu}{\lambda-\mu}
\]
gives $p(H)=ee^\dagger$ and
$p(\widetilde H)=\widetilde e\widetilde e^\dagger$ for unit
eigenvectors. Here the product runs over distinct values.
For a word $w$ write $w$ and $\widetilde w$ for its two evaluations.
The vectors $we$ and $\widetilde w\widetilde e$, indexed by all
words of length at most $D-1$ including the empty word, have
identical Gram matrices. In fact,
\begin{equation}
 \begin{aligned}
 (ue)^\dagger(ve)
 &=\tr\bigl(p(H)u^\dagger v\bigr)
   =\tr\bigl(p(\widetilde H)\widetilde u^\dagger\widetilde v\bigr)\\
 &=(\widetilde u\widetilde e)^\dagger(\widetilde v\widetilde e),
 \qquad (s-1)+2(D-1)\leq3D-3\leq L .
 \end{aligned}
 \label{eq:specht-gram}
\end{equation}
Here $u^\dagger$ is the reversed word because the letters are
Hermitian.

Let $E_j=\operatorname{span}\{we:|w|\leq j\}$. Since
$E_{j+1}=E_j+HE_j+KE_j$, equality at consecutive steps implies
invariance thereafter. Starting from dimension one, the spaces grow
strictly until they stabilize, so $E=E_{D-1}$ is invariant and,
by Hermiticity, reducing. The same holds for $\widetilde E$.
Gram equality identifies every linear dependency by its squared
norm. Hence $we\mapsto\widetilde w\widetilde e$ extends to a unitary
$U:E\to\widetilde E$. For either generator $G$ it satisfies
$UGx=\widetilde G Ux$ on $E_{D-2}$ by prefixing a letter.

If $E_{D-2}=E$, we have the required intertwining. Otherwise strict
growth at every step forces $\dim E=D$ and $\dim E_{D-2}=D-1$.
The Hermitian difference $U^\dagger\widetilde G U-G$ annihilates
this hyperplane and has range in its orthogonal complement. Its
only possible nonzero entry in an adapted basis is the last diagonal
entry. The length-one traces agree, so this entry vanishes as well.
This saves the extra letter one would spend testing the last
diagonal matrix element directly.

Subtract the now identical traces on the matched summands from the
two lists. Every word is block diagonal for the reducing decompositions,
so equality through $L$ persists on the complements. Repeat until
the space is exhausted or no real combination has a simple eigenvalue.

\medskip
\noindent\textbf{Step 3. A pencil with no simple eigenvalue.}
Assume from here on that $d\leq7$ and a nonzero space remains.
Choose $H$ to maximize the number $s$ of distinct eigenvalues
over the real pencil. By the common spectra it is maximal for both
pairs. Each multiplicity $m_i$ is at least two, so
$s\leq\lfloor D/2\rfloor\leq3$. If $s=1$ both Hermitian letters
are scalar and their traces suffice. Otherwise use separate
unitaries to put the first letters in the same form
\[
 H=\widetilde H=\bigoplus_{i=1}^s h_i I_{V_i},\qquad
 P_i=\prod_{j\ne i}\frac{H-h_j I}{h_i-h_j},\qquad
 \dim V_i=m_i .
\]
Write $K_{ij}:V_j\to V_i$ for the blocks of $K$.

We need \eqref{eq:wg-block-moments} with the \emph{same} scalars
for both inputs. To see how they are recovered, take $t$ real and
small. The eigenvalues of $H+tK$ near $h_i$ form a cluster of
multiplicity $m_i$ by continuity. A split in any cluster would
give more than $s$ distinct eigenvalues. Thus the entire cluster
equals one $\lambda_i(t)$. With $R=V_i^\perp$ the complementary
block $\lambda_i(t)I-H_{RR}-tK_{RR}$ is invertible for small $t$.
The Schur complement on $V_i$ has nullity $m_i$ by Hermiticity,
so it vanishes. Equivalently,
\[
 (\lambda_i(t)-h_i)I
 =tK_{ii}+t^2K_{iR}
   \bigl(\lambda_i(t)I-H_{RR}-tK_{RR}\bigr)^{-1}K_{Ri}.
\]
Divide by $t$ and pass to the limit. The scalar left side forces
$K_{ii}=\alpha_i I$. Subtract $t\alpha_i I$, divide by $t^2$ and
pass to the limit again. The inverse tends to the direct sum of
$(h_i-h_j)^{-1}I_{V_j}$ over $j\ne i$. Consequently
\begin{equation}
 K_{ii}=\alpha_i I,\qquad
 \sum_{j\ne i}\frac{K_{ij}K_{ji}}{h_i-h_j}=\beta_i I .
 \label{eq:specht-block}
\end{equation}
Taking traces recovers the real scalars from the common lists,
since
\[
 m_i\alpha_i=\tr(P_iK),\qquad
 m_i\beta_i=\sum_{j\ne i}\frac{\tr(P_iKP_jK)}{h_i-h_j}.
\]
The two costs are at most $s$ and $2s$. For $s=2$, the product
$K_{12}K_{12}^\dagger=(h_1-h_2)\beta_1 I$ fixes all singular
values of the rectangular block. Its size is known, so singular
value decompositions match the block by unitaries on $V_1,V_2$
even if it vanishes. The scalar diagonal blocks are preserved.
This finishes every residual case with $D\leq5$.

\medskip
\noindent\textbf{Step 4. Four short traces for three eigenspaces.}
If $s=3$ then $D=6$ or $7$ and the multiplicities are $(2,2,2)$
or a permutation of $(2,2,3)$. Choose $\dim V_1=2$ and write
\[
 K=\begin{pmatrix}
  \alpha_1 I&A&B\\
  A^\dagger&\alpha_2 I&C\\
  B^\dagger&C^\dagger&\alpha_3 I
 \end{pmatrix},\qquad
 M=AA^\dagger,\qquad Z=ACB^\dagger .
\]
Here $A:V_2\to V_1$, $B:V_3\to V_1$ and $C:V_3\to V_2$.
We first recover the simultaneous unitary orbit of $M,Z$ on
$V_1$, then show that it determines the three rectangular blocks.
Solving \eqref{eq:specht-block} gives
\begin{equation}
 BB^\dagger=f(M),\qquad CC^\dagger=g(A^\dagger A),\qquad
 B^\dagger B=h(C^\dagger C),
 \label{eq:specht-affine}
\end{equation}
where the common real affine functions have nonzero slopes,
\[
 \begin{aligned}
 f(x)&=(h_1-h_3)\left(\beta_1-\frac{x}{h_1-h_2}\right),\\
 g(x)&=(h_2-h_3)\left(\beta_2-\frac{x}{h_2-h_1}\right),\\
 h(x)&=(h_3-h_1)\left(\beta_3-\frac{x}{h_3-h_2}\right).
 \end{aligned}
\]
Constants in matrix polynomials multiply the appropriate identity.

On the whole residual space put
\[
 X=P_1KP_2K,\qquad F=P_1KP_2\bigl(K^2-(\alpha_1+\alpha_2)K\bigr).
\]
Both have range in $V_1$ and their restrictions to $V_1$ are
$M,Z$, respectively. Indeed,
$(K^2)_{21}=(\alpha_1+\alpha_2)A^\dagger+CB^\dagger$.
In $V_1\oplus V_1^\perp$ every nonempty product of $X,F$ has zero
bottom block row. Its trace thus equals the trace of the product
of the restrictions. Each $P_i$ has degree two in $H$, giving
\begin{equation}
 \begin{array}{c|cccc}
  \text{Trace on }V_1&\tr M&\tr M^2&\tr Z&\tr(MZ)\\
  \text{Full trace}&\tr X&\tr X^2&\tr F&\tr(XF)\\ \hline
  \text{Maximum length}&6&12&7&13
 \end{array}
 \label{eq:specht-four}
\end{equation}
All four agree since $L\geq15$. The first two fix the eigenvalues
of the Hermitian $2\times2$ matrix $M$. Diagonalize $M$ and
$\widetilde M$ in the same order.

\medskip
\noindent\textbf{Step 5. Determining the compressed pair.}
Two operator identities supply the remaining information without
any additional trace comparison. First, $K$ has at most three
distinct eigenvalues by maximality of $s$. Reducing $x^3$ modulo
the product of $x-\mu$ over these distinct eigenvalues gives
$K^3=q_2K^2+q_1K+q_0I$ with common real coefficients. Direct
multiplication yields
\[
 \begin{aligned}
 (K^2)_{11}&=\alpha_1^2 I+M+f(M),\\
 (K^3)_{11}&=\alpha_1^3 I+(2\alpha_1+\alpha_2)M
        +(2\alpha_1+\alpha_3)f(M)+Z+Z^\dagger .
 \end{aligned}
\]
The $(1,1)$ block of the cubic identity now gives
$Z+Z^\dagger=R(M)$ for a common real affine function $R$.
Second, by \eqref{eq:specht-affine},
\begin{equation}
 \begin{aligned}
 ZZ^\dagger
 &=AC(B^\dagger B)C^\dagger A^\dagger
   =A h(CC^\dagger) CC^\dagger A^\dagger\\
 &=M h\bigl(g(M)\bigr)g(M)=:S(M).
 \end{aligned}
 \label{eq:specht-norm}
\end{equation}
Here $C h(C^\dagger C)=h(CC^\dagger)C$ and
$A p(A^\dagger A)A^\dagger=M p(M)$ for every polynomial $p$,
as follows by multiplying out each monomial. No rank condition
has entered.

\emph{Two eigenvalues of $M$.}
For $M=\diag(a_1,a_2)$ with $a_1\ne a_2$, the last two traces
in \eqref{eq:specht-four} fix $z_{11},z_{22}$ by
\[
 z_{11}+z_{22}=\tr Z,\qquad
 a_1z_{11}+a_2z_{22}=\tr(MZ).
\]
The off-diagonal entry of $Z+Z^\dagger=R(M)$ and the first
diagonal entry of \eqref{eq:specht-norm} give
\[
 z_{21}=-z_{12}^*,\qquad |z_{12}|^2=S(a_1)-|z_{11}|^2 .
\]
A diagonal unitary preserving $M$ matches the phase of $z_{12}$
and hence also $z_{21}$. If $z_{12}=0$ both already agree.

\emph{One eigenvalue of $M$.}
For $M=aI_2$ the two identities instead give
\[
 Z=xI_2+\mathrm iY,\qquad x=R(a)/2,\qquad
 Y=Y^\dagger,\qquad Y^2=(S(a)-x^2)I_2 .
\]
Put $b=\sqrt{S(a)-x^2}\geq0$. At $b=0$ Hermiticity gives $Y=0$.
Otherwise the multiplicities of $b,-b$ sum to two and their
difference is $\operatorname{Im}\tr Z/b$. Thus the spectral theorem
matches $Y$ by a unitary preserving $M$. In both cases a single
unitary change on $V_1$ has made $\widetilde M=M$ and
$\widetilde Z=Z$.

\medskip
\noindent\textbf{Step 6. Recovering the rectangular blocks, including kernels.}
The equalities for $M$ and $f(M)$ identify $AA^\dagger$ and
$BB^\dagger$ with their tilded counterparts. For example,
$A^\dagger v\mapsto\widetilde A^\dagger v$ is a well-defined
isometry of the ranges by equality of the Gram matrices. Extending
it to a unitary $U_2$ on $V_2$ gives $\widetilde A U_2=A$.
An independent change on $V_3$ matches $B$. The two interior
basis changes cancel in $ACB^\dagger$, so $Z$ remains fixed.

With $A,B$ identical, \eqref{eq:specht-affine} fixes $CC^\dagger$
and $C^\dagger C$ via $g$ and $h^{-1}$. For each positive eigenvalue
$\lambda$ of $C^\dagger C$ set
\[
 E_2=\ker(CC^\dagger-\lambda I),\qquad
 E_3=\ker(C^\dagger C-\lambda I).
\]
Both $C/\sqrt{\lambda}$ and $\widetilde C/\sqrt{\lambda}$ map
$E_3$ unitarily onto $E_2$. On $E_2$ the operator $A^\dagger A$
equals $aI$ with $a=g^{-1}(\lambda)$, and on $E_3$ the operator
$B^\dagger B$ equals $bI$ with $b=h(\lambda)$. Both are nonnegative.
We choose further changes $U_2,U_3$ on these spaces as follows.
\begin{itemize}
\item If $ab>0$, restriction of
$A^\dagger ZB=A^\dagger A\,C\,B^\dagger B$ to $E_3$ gives
$ab\,C|_{E_3}$. Thus the blocks already agree. Use the identity
on both spaces.
\item If $a=0$, then $E_2\subseteq\ker A$. Set
$U_2=\widetilde C C^\dagger/\lambda$ on $E_2$ and $U_3=I$ on
$E_3$. These are unitary and preserve $A,B$. On $E_3$ one has
$U_2^\dagger\widetilde C U_3=C\widetilde C^\dagger\widetilde C/\lambda=C$.
\item If $a>0$ and $b=0$, then $E_3\subseteq\ker B$. Use $U_2=I$
and $U_3=\widetilde C^\dagger C/\lambda$ on $E_3$. This preserves
$A,B$ and gives
$U_2^\dagger\widetilde C U_3=\widetilde C\widetilde C^\dagger C/\lambda=C$.
\end{itemize}
Distinct $\lambda$ give orthogonal spaces, so take the direct sum
of these unitaries and the identity on the remaining spaces. Both
blocks vanish on the common kernel of $C^\dagger C$. This matches
all three blocks while preserving $H$ and the scalar diagonal
blocks of $K$. Reassembling the reducing summands of Step~2 and
undoing the changes of letters proves the upper bound.
\end{proof}

\begin{corollary}[Simple spectrum in the Hermitian span and the transpose test]
\label{cor:specht-simple}
For every $d\geq3$ the optimal cutoff in \eqref{eq:specht-cutoff}
is $3d-3$ if the real span of the Hermitian letters of one input
contains a matrix with simple spectrum. For the comparison
$\widetilde T=T^{\mathsf T}$ the cutoff is also sharp, both under
this hypothesis in every $d\geq3$ and without it for $3\leq d\leq7$.
\end{corollary}
\begin{proof}
The corresponding combination for the other input has the same
spectrum. On each nonzero reducing complement the selected
combination still has simple spectrum, so Step~2 exhausts the space.
For the transpose comparison the upper bounds follow by restriction.
The example in Step~1 has simple $H$ and is a transpose pair, so
\eqref{eq:specht-sixteen} attains both lower bounds.
\end{proof}

For the hierarchy this proves sharpness of the two-letter reversal
test \eqref{eq:VT-trace} in the indicated ranges, since transposing
each letter reverses the trace word. The same lengths suffice in
\eqref{eq:search-J-trace} and \eqref{eq:UA-trace} by comparing
$T$ with $T^\dagger$ or $T^*$, respectively. Sharpness for these
two special comparisons would require separate lower bounds.
The four-letter tests retain their general bound. We now turn
to the unrestricted comparison in general dimension, where the
cyclic reduction can stop at a pencil with no simple eigenvalue.

\section{Repeated eigenvalues and the conjectured cutoff in Specht's criterion}
\label{sec:specht-general}

\paragraph{Conjecture for unrestricted inputs.}
For two arbitrary complex matrices of the same size, the least
uniform cutoff in \eqref{eq:specht-cutoff} satisfies
\begin{equation}
 \boxed{\ \tau(d)=3d-3\qquad(d\geq3).\ }
 \label{eq:specht-conjecture}
\end{equation}
The lower bound is proved for every such $d$ by
\eqref{eq:specht-sixteen}. The open implication is that agreement
through $3d-3$ forces unitary similarity without any restriction
on the Hermitian pencil. One simple eigenvalue suffices to match
a nonzero reducing summand by Step~2 of \cref{thm:specht-exact}.
After cancelling all common irreducible summands, any nonempty
counterexample must therefore have repeated eigenvalues throughout
the real pencil, in the sense that \emph{no} real combination
has a simple eigenvalue. Cancellation preserves the original
trace equalities, since every word trace is additive on direct sums.

We give a sufficient length in arbitrary dimension in
\cref{thm:specht-log}. The proof separates two uses of dimension.
At a fixed eigenspace the dimensions of successive layers give
a linear bound on multiplicities. When we construct a sequence of
smaller eigenspaces by polynomial interpolation, we must also
count the letters used to reach each of them. Finally
\cref{thm:specht-period} restricts the form of a first word
that could disprove \eqref{eq:specht-conjecture}.

\paragraph{Compressions at a fixed subspace.}
For one Hermitian pair $H,K$ on $\C^d$, put
\[
 \mathcal W_j=\Span_{\C}\{w(H,K): |w|\leq j\},\qquad
 \mathcal W_{-1}=0.
\]
The empty word is $I$. Let $E:\C^r\to\C^d$ be an isometry with
range $V\ne0$, and write $P=EE^\dagger$. Identify $V$ with
$\C^r$ by $E$. Set
\begin{equation}
 C_w=E^\dagger wE,\qquad
 \mathcal B_k=\operatorname{alg}\{C_w:|w|\leq k\},\qquad
 \mathcal L_j=\mathcal W_j V,\qquad
 m_k=\min_{0\ne B\in\mathcal B_k}\rank B .
 \label{eq:specht-corners}
\end{equation}
Here $\mathcal L_j$ denotes the span of the indicated vectors.
The algebras are unital and closed under adjoints because the
letters are Hermitian. Products of their generators can have
arbitrary length. In particular $m_0=r$ and $m_k$ is nonincreasing.
Let $R$ be the first index with $\mathcal L_R=\mathcal L_{R+1}$
and write $D=\dim\mathcal L_R$. This space reduces both letters.

\begin{proposition}[Simultaneous tensor decompositions and a multiplicity bound]
\label{prop:specht-tensor}
For each $k$, write the orthogonal decomposition on $V$ as
\[
 V=\bigoplus_\alpha \C^{d_\alpha}\otimes\C^{c_\alpha},
 \qquad
 \mathcal B_k=\bigoplus_\alpha M_{d_\alpha}(\C)\otimes I_{c_\alpha}.
\]
The indices and dimensions may depend on $k$. Then $m_k=\min_\alpha
c_\alpha$. For $0\leq j\leq b=\lfloor k/2\rfloor$ there are
simultaneous identifications
\begin{equation}
 \mathcal L_j\simeq\bigoplus_\alpha F_{\alpha,j}\otimes\C^{c_\alpha},
 \qquad F_{\alpha,j}\subseteq F_{\alpha,j+1}\quad(j<b).
 \label{eq:specht-tensor}
\end{equation}
Both letters act from $\mathcal L_j$ to $\mathcal L_{j+1}$ for
$j<b$ by maps on the first factors tensored with the corresponding
identities. For odd $k$ the same assertion holds for their
compressions to $\mathcal L_b$. The commutant actions for successive
$k$ agree on their common spaces when restricted to
$\mathcal B_{k+1}'\subseteq\mathcal B_k'$.

For $B=2R+1$ the algebra $\mathcal B_B$ already contains every
compression, and
\begin{equation}
 \boxed{\quad
 \sum_{j=0}^R m_{2j}\leq D,\qquad
 \sum_{k=0}^B m_k
   =(B+1)m_B+\sum_{k=1}^B k(m_{k-1}-m_k)
   \leq 2D\leq2d .\quad}
 \label{eq:specht-area}
\end{equation}
\end{proposition}

\begin{proof}
For the algebra decomposition, choose a maximal orthogonal
family of nonzero minimal projections in $\mathcal B_k$. Their
sum is $I$, since a nonzero complementary projection would contain
another minimal one. On the range of a minimal projection the
diagonal corner consists of scalars. Otherwise a nonscalar
Hermitian part would give a smaller spectral projection by
interpolation. For two such projections $P_i,P_j$ and nonzero
$X\in P_i\mathcal B_kP_j$, both $X^\dagger X$ and $XX^\dagger$
are positive multiples of the respective identities on the two
ranges. Their nonzero eigenvalues agree, so $X$ is a scalar
multiple of a unitary between the ranges. For any other $Y$ in
the same corner, $X^\dagger Y$ is scalar on the source, whence
$Y$ is a multiple of $X$. Nonzero corners define equivalence
classes of projections, by adjoints and composition. Transport a
basis from one range in each class to all the others. The transport
maps and their products give matrix units with a common identity
factor. This proves the displayed decomposition. It also gives
\[
 \mathcal B_k'=\bigoplus_\alpha I_{d_\alpha}\otimes
          M_{c_\alpha}(\C),\qquad \mathcal B_k''=\mathcal B_k.
\]
A rank-one matrix on a first factor supported in just one summand
attains the least possible nonzero rank $\min_\alpha c_\alpha$.

On the direct sum of copies of $\C^r$ indexed by words through
length $b$, consider
\[
 \Phi((x_w)_w)=\sum_{|w|\leq b}wE x_w,\qquad
 (\Phi^\dagger\Phi)_{u,w}=C_{u^\dagger w}\in\mathcal B_k.
\]
After grouping factors this Gram matrix has the form
$\bigoplus_\alpha G_\alpha\otimes I_{c_\alpha}$ with
$G_\alpha\geq0$. The quotient by its kernel, with the induced
Gram inner product, is isometric to $\mathcal L_b$. The images of
the coordinate lists through length $j$ are nested and give
\eqref{eq:specht-tensor}. More explicitly, every $S\in\mathcal B_k'$
acts by $wEx\mapsto wESx$. The block diagonal action of $S$ on
the word list commutes with the Gram matrix, so this rule respects
all dependencies and adjoints. The formula is unchanged when
$k$ increases and $S$ belongs to the smaller commutant.
Prefixing a letter commutes with the action below level $b$.
For $k=2b+1$, the additional blocks
$E^\dagger u^\dagger G w E$, $G=H,K$, also belong to
$\mathcal B_k$. Their matrix elements give the assertion for the
compressions to the last level.

Apply this construction separately at $k=2j$ for each $0\leq j\leq R$.
With $\mathcal L_{-1}=0$ the layer
$\mathcal L_j\ominus\mathcal L_{j-1}$ is nonzero by the choice
of $R$. Its dimension is
\[
 \sum_\alpha c_\alpha
   \bigl(\dim F_{\alpha,j}-\dim F_{\alpha,j-1}\bigr)\geq m_{2j},
 \qquad F_{\alpha,-1}=0 .
\]
Summing the orthogonal layer dimensions gives the first inequality.
Since $m_{2j+1}\leq m_{2j}$, pairing even and odd indices gives
the second. Expanding the weighted differences proves the identity
in \eqref{eq:specht-area}.

At $k=B$ each $S\in\mathcal B_B'$ extends to $\mathcal L_R$
and commutes with both restricted letters by the odd-level assertion.
The extension and its adjoint preserve $V$, so $S$ commutes with
every $C_w$, including those of length greater than $B$.
The double commutant identity proves the claim. When
$P\in\operatorname{alg}(H,K)$, the space of all compressions
$E^\dagger\operatorname{alg}(H,K)E$ is itself closed under
products by insertion of $P$, hence equals $\mathcal B_B$.
\end{proof}

\paragraph{What a scalar compression determines.}
If $C_w=c_w I_r$ for $|w|\leq 2j$, then
$\mathcal L_j=F_j\otimes\C^r$ in the preceding identification.
For an orthonormal basis of the second factor, the $r$ lists
of word vectors are orthogonal copies of the same list, since
\[
 \langle uEx,wEy\rangle=c_{u^\dagger w}\langle x,y\rangle
       \qquad (|u|,|w|\leq j).
\]
The data through $2j+1$ similarly determine the compressed letters
from $c_{u^\dagger G w}$. Conversely every word through $2j$ is
$u^\dagger w$ with the indicated lengths, and any additional word
at $2j+1$ has the form $u^\dagger G w$. Thus these Gram and
generator matrices characterize the whole scalar interval.
If the space has stabilized, equal scalar data with equal $r$ on
two inputs identify a common reducing summand. Indeed the
correspondence of word vectors preserves their Gram matrices,
hence extends to a unitary, and the generator matrix elements
intertwine the two restrictions.

For $r>1$, a scalar interval is a delay in separating directions
inside $V$. Formula \eqref{eq:specht-area} counts all decreases
of the least multiplicity at this \emph{fixed} space. A product
$C_{w_1}\cdots C_{w_h}$, however, lifts to
$E^\dagger w_1P w_2P\cdots P w_h E$. The integer $k$ bounds
each $|w_i|$ separately and gives no bound in this argument on $h$.
The estimate $2d$ is for one input. Applying it to the direct
sum of the two inputs would give $4d$.

\subsection{An unrestricted upper bound by successive spectral projections}
\label{sec:specht-iteration}

Let $s$ be the maximum number of distinct eigenvalues of a real
combination of $H,K$. Every such combination is Hermitian, hence
has minimal polynomial of degree at most $s$. We first use this
fact to bound the number of letters needed to split any current
subspace or to recognize a reducing summand.

\begin{lemma}[Growth during a scalar interval]
\label{lem:specht-delay}
Let $s\geq2$ and let $P=EE^\dagger$ now have rank $t\geq1$.
Put
\[
 \mathcal M_j=\mathcal W_j P,\quad \mathcal M_{-1}=0,\qquad
 a=\lfloor d/t\rfloor,\quad b=a-\lceil a/s\rceil,\quad m=2b+2 .
\]
If $\mathcal M_i$ grows strictly through level $j$ and
$z=\dim\mathcal M_j$, then
\begin{equation}
 j\leq z-\lceil z/s\rceil.
 \label{eq:specht-map-growth}
\end{equation}
Either some Hermitian polynomial of degree at most $m$ has
nonscalar compression to $V$, or $\mathcal W_b V$ reduces the
pair and its restrictions are $t$ identical copies determined
by the scalar data through $2b+1$. In particular
\begin{equation}
 m\leq 2(1-1/s)d/t+2 .
 \label{eq:specht-delay}
\end{equation}
\end{lemma}
\begin{proof}
Let $Q_i=\mathcal M_i/\mathcal M_{i-1}$. For $i<j$ the maps
$Q_i\to Q_{i+1}$ induced by left multiplication by $H,K$ cannot
both vanish, since
$\mathcal M_{i+1}=\mathcal M_i+H\mathcal M_i+K\mathcal M_i$.
Choose a single real combination $G$ for which all these maps
are nonzero, avoiding a finite union of proper real linear
subspaces of the coefficient plane.

Break the chain of $j$ arrows at every interior $Q_i$ of dimension
greater than one. Since $\sum_{i=0}^j\dim Q_i=z$ there are at most
$z-j-1$ breaks. Within each segment all interior spaces are lines,
so the composite is nonzero. Indeed the first arrow onto a line is
surjective, each interior arrow on lines is invertible, and the
last arrow from a line is injective. A single arrow is already
nonzero. For a segment of length $h$ starting at $i$ this composite
is induced by $G^h$. If $h\geq s$, the minimal polynomial expresses
$G^h$ using powers of degree less than $h$, whose images lie in
$\mathcal M_{i+h-1}$. This contradicts nonvanishing. Hence
$j\leq(z-j)(s-1)$, giving \eqref{eq:specht-map-growth} by integrality.
The assertion is immediate for $j=0$.

If all compressions through $2l$ are scalar, then for every
$X,Y\in\mathcal M_l$,
\[
 X^\dagger Y=\frac{\tr(X^\dagger Y)}{t}P .
\]
An orthonormal basis for the inner product on the right therefore
consists of maps whose restrictions to $V$ are isometries with
mutually orthogonal ranges. Thus $t\dim\mathcal M_l\leq d$.
Suppose all compressions through $m$ are scalar. At $l=b+1$ we
obtain $z\leq a$. Strict growth to this level is impossible by
\eqref{eq:specht-map-growth}, since $z-\lceil z/s\rceil$ is
nondecreasing and equals $b$ at $z=a$. Equality at any step gives
stabilization thereafter, so $\mathcal M_b=\mathcal M_{b+1}$.
Taking spans of ranges gives the same stabilization for
$\mathcal W_b V$. The scalar Gram argument after
\cref{prop:specht-tensor} now identifies the restrictions.
If some compression is nonscalar, at least one of the Hermitian
parts $(w+w^\dagger)/2$ and $(w-w^\dagger)/(2\mathrm i)$ has
nonscalar compression for a suitable word $w$. Finally,
$b\leq(1-1/s)a$ proves \eqref{eq:specht-delay}.
\end{proof}

The construction counts the degrees of the
projectors at every split. See \cref{sec:specht-priority} for
the comparison with \cite[Theorem~B]{SprungTerseness}.
\begin{theorem}[A sufficient Specht length in arbitrary dimension]
\label{thm:specht-log}
For $d\geq2$ let
\[
 C_0=3-\log_2(\ln 2)-\frac{1}{\ln 2}
             +\frac{1}{2\mathrm e\ln 2}<2.352 .
\]
Then
\begin{equation}
 \boxed{\ \tau(d)\leq
  \left\lfloor d\bigl(\log_2 d-\log_2\log_2 d+C_0\bigr)\right\rfloor .\ }
 \label{eq:specht-log}
\end{equation}
More precisely, when $s\geq2$ a common nonzero reducing summand
can be matched from trace agreement through
\begin{equation}
 B(d,s)=d\left[(1-1/s)\log_2(d/s)+3-1/s\right].
 \label{eq:specht-first}
\end{equation}
A real length bound always means its integer part.
\end{theorem}

\begin{proof}
\emph{Starting the comparison.}
The first $d$ traces of powers of every real combination determine
the common pencil spectra by Newton's identities. These traces
are available under \eqref{eq:specht-first}. Choose a maximizing
direction as $H$. A smallest eigenspace has rank $r\leq d/s$.
Its projector is a common polynomial of degree $s-1$ by
interpolation at the $s$ distinct eigenvalues. Here a common
polynomial uses identical coefficients on both inputs. Its two
values need not be identical matrices.

\emph{The cost of one split.}
Suppose that such a polynomial of degree at most $q$ gives
orthogonal projections of rank $t\geq2$ on both sides. Reuse
$P,V,E$ for the current projection, space and isometry on the
first side. Use $m$ from \cref{lem:specht-delay}. We first show
that $t(q+m)$ letters suffice for this step, then verify that
this cost is available at every step. The test for a scalar
compression of a word $w$ is
\[
 \left\|P wP-\frac{\tr(Pw)}{t}P\right\|_{\mathrm F}^{\,2}
  =\tr(Pw^\dagger Pw)-\frac{|\tr(Pw)|^2}{t}=0 .
\]
The trace terms cost at most $2(q+|w|)$ by cyclicity and
$P^2=P$. Thus scalarity and the scalar values agree through $m$
whenever the first side remains scalar there. In this case the
lemma and the common Gram data match a reducing summand.

Otherwise choose a Hermitian polynomial $F$ of degree
$\ell\leq m$ with nonscalar compression. The first $t$ power
sums of its restriction after compression agree, because
\[
 \tr\bigl((E^\dagger F E)^i\bigr)=\tr\bigl((PF)^i\bigr),
 \qquad i(q+\ell)\leq t(q+m)\quad(1\leq i\leq t).
\]
Newton's identities determine all $t$ eigenvalues, including
zeros. Let $h\geq2$ be the number of distinct ones and choose
a smallest eigenspace of rank $t'\leq t/h$. Interpolation on
$V$ uses a polynomial of degree $h-1$ in $E^\dagger F E$.
Upon lifting, the identity becomes $P$ and a monomial of degree
$i$ becomes $P(FP)^i$. Thus the matched new projector has degree
at most
\[
 q'=h q+(h-1)\ell,\qquad
 t'q'\leq tq+(t-t')\ell .
\]
The trace of a product permits the end projections to coalesce.
Constructing the projector itself requires both ends.

\emph{Accumulated cost.}
Put $\eta=1-1/s$ and $y=t/t'\geq2$. From
\eqref{eq:specht-delay},
\begin{align}
 t'q'&\leq tq+2\eta d(1-1/y)+2(t-t')\notag\\
     &\leq tq+\eta d\log_2 y+2(t-t').
 \label{eq:specht-split}
\end{align}
Indeed $\log_2 y-2(1-1/y)$ is zero at two and has derivative
$(y-2\ln 2)/(y^2\ln 2)>0$ for $y\geq2$. Summing the successive
logarithms and rank differences from the initial pair $(r,s-1)$
gives
\begin{align}
 tq&\leq r(s-1)+\eta d\log_2(r/t)+2(r-t)\notag\\
   &\leq d(1+1/s)+\eta d\log_2\!\left(\frac{d}{st}\right)-2t .
 \label{eq:specht-degree}
\end{align}
This estimate holds initially by $r\leq d/s$. Whenever it holds,
the next required length satisfies
\[
 t(q+m)\leq d(1+1/s)+\eta d\log_2\!\left(\frac{d}{st}\right)
                  +2\eta d
          =B(d,s)-\eta d\log_2 t\leq B(d,s).
\]
Hence each comparison is justified before making the next split,
and \eqref{eq:specht-split} maintains the estimate.

\emph{Reaching rank one.}
Ranks fall at least by half at every split. If no summand has yet
been matched, we reach $P=ee^\dagger$ of rank one. Now
$\dim\mathcal M_j=\dim\mathcal W_j e$ since $wP=(we)e^\dagger$.
By \eqref{eq:specht-map-growth} the last strict growth level
on either side is at most $R_1=d-\lceil d/s\rceil$.
For $|u|,|v|\leq R_1$ the traces of $P u^\dagger v$ and
$P u^\dagger Gv$, $G=H,K$, identify the cyclic spaces and
their restricted letters as in \eqref{eq:specht-gram}.
By \eqref{eq:specht-degree} at $t=1$, their cost is
\[
 q+2R_1+1\leq d(1+1/s)+\eta d\log_2(d/s)-2+2\eta d+1
             = B(d,s)-1 .
\]
This proves the one-summand assertion.

\emph{A uniform bound after cancellation.}
The maximizing number $s$ can change on the complement.
For $x=\log_2 d\geq1$ rewrite
\[
 \frac{B(d,s)}{d}=x-\left(\log_2 s+\frac{x}{s}\right)
                    +3+\frac{\log_2 s-1}{s}.
\]
On $s>0$ the bracket is minimized at $s=x\ln2$ and the last
fraction is maximized at $s=2\mathrm e$. Indeed their derivatives
are $(s/\ln2-x)/s^2$ and $(1/\ln2+1-\log_2 s)/s^2$.
Substitution bounds the last display by $x-\log_2 x+C_0$.
The function $2^x(x-\log_2 x+C_0)$ is increasing for $x\geq1$.
Its derivative divided by $2^x$ equals
\[
 (\ln2)(x-\log_2 x+C_0)+1-\frac1{x\ln2}>0 ,
\]
using $x-\log_2 x\geq0$ and $C_0>2$. Subtracting the matched
traces therefore leaves enough data for every smaller complement
of dimension at least two. In dimension one or when $s=1$ the
letters are scalar and their first traces suffice. Induction and
integrality give \eqref{eq:specht-log}.
\end{proof}

The logarithm in this proof enters in \eqref{eq:specht-split}.
For a succession of equal halves, the term $2\eta d(1-1/y)$
costs $\eta d$ at every step. The lemma bounds each delay using
the entire ambient dimension. In contrast, \eqref{eq:specht-area}
uses disjoint orthogonal layers at a fixed initial space. To
replace the former estimate by the latter one would have to
control the lengths of products realizing the smaller subspaces
and transfer them to both inputs at the same cost.

\paragraph{A sufficient condition that charges each lost direction once.}
There is a second way of using a fixed initial projector. It gives
an actual word length in terms of the dimensions of kernels of
polynomial relations. These dimensions differ from the algebraic
multiplicities in \eqref{eq:specht-corners}.

\begin{proposition}[A weighted determinant of annihilating relations]
\label{prop:specht-weight}
Let a common polynomial of degree at most $q$ give orthogonal
projectors $P,\widetilde P$ of equal rank $t>0$, with ranges
$V,\widetilde V$. Fix a unit vector $e\in V$ on the first input.
Let $a$ be the first level for which $\mathcal W_a e$ spans its
cyclic space. For $0\leq j\leq a+1$ put
\begin{align*}
 \mathcal I_j&=\{f:\deg f\leq j,\ f(H,K)e=0\},\\
 \widetilde Z_j&=\{x\in\widetilde V:
           f(\widetilde H,\widetilde K)x=0\ \text{for all } f\in\mathcal I_j\},
 \qquad \widetilde z_j=\dim\widetilde Z_j .
\end{align*}
The polynomials are noncommutative and their coefficients are
taken from the relations on the first input. If
$\widetilde Z_{a+1}\ne0$ the inputs share a nonzero reducing
summand up to unitary equivalence. Otherwise a trace difference
occurs by length
\begin{equation}
 tq+2\sum_{j=0}^{a}\widetilde z_j .
 \label{eq:specht-weight}
\end{equation}
\end{proposition}
\begin{proof}
Choose words $w_i$ through length $a$ for which $w_i e$ form a
basis of the cyclic space, with $w_1=1$. Express
$G w_i e=\sum_l b^G_{li} w_l e$ for $G=H,K$.
The polynomials $G w_i-\sum_l b^G_{li}w_l$ belong to
$\mathcal I_{a+1}$. For nonzero $x\in\widetilde Z_{a+1}$ the
map $S:w_i e\mapsto\widetilde w_i x$ therefore intertwines both
letters and sends $e$ to $x$. Its kernel and range are reducing
because the letters are Hermitian. On the orthogonal complement
of the kernel, $S^\dagger S$ commutes with the restricted letters,
so $S(S^\dagger S)^{-1/2}$ gives the required unitary.

Suppose instead that $\widetilde z_{a+1}=0$. For each
$1\leq j\leq a+1$ choose a basis $\mathcal F_j$ of $\mathcal I_j$
and set
\[
 F_j=\sum_{f\in\mathcal F_j}f^\dagger f,\qquad
 A_j=E^\dagger F_j E,\qquad
 \widetilde A_j=\widetilde E^\dagger\widetilde F_j\widetilde E .
\]
Here $E,\widetilde E$ are isometries onto the two ranges.
All these compressed matrices are positive semidefinite.
On the first side they have a common null vector $E^\dagger e$,
so $\det(\sum_j x_j A_j)$ vanishes identically. On the second
side the kernels are precisely $\widetilde E^\dagger\widetilde Z_j$.
They decrease from dimension $\widetilde z_0=t$ to zero. Put
$b_j=\widetilde z_{j-1}-\widetilde z_j$. The coefficient of
$\prod_j x_j^{b_j}$ in $\det(\sum_j x_j\widetilde A_j)$ is
strictly positive. Indeed, for $x_j\geq0$ stack the matrices
$\sqrt{x_j}\,\widetilde A_j^{1/2}$ vertically. The determinant
of their Gram matrix is the sum of squared absolute values of
the maximal minors by Cauchy--Binet. The row spaces of the
successive square roots are nested, since their kernels decrease.
Extend a basis of the preceding row space by $b_j$ actual rows
from the next group. At the last group these rows give a nonzero
minor contributing to precisely the indicated coefficient.

Newton's identities express a determinant of size $t$ as a
polynomial in the power traces through $t$. In the selected
coefficient every resulting product of traces uses $b_j$ copies
of $A_j$ in total. A trace of $h$ compressed factors needs only
$h$ copies of $P$ by cyclicity, and $\deg F_j\leq2j$. Hence all
individual traces used cost at most
\[
 tq+2\sum_{j=1}^{a+1} j b_j
    =tq+2\sum_{j=0}^{a}\widetilde z_j ,
\]
where the last kernel is zero. Equal word traces through that
length would make the two coefficients equal, a contradiction.
\end{proof}

For a smallest pencil eigenspace $q=s-1$ and $t\leq d/s$.
Thus one possible route to \eqref{eq:specht-conjecture} would be
to find a seed for which, whenever the final kernel vanishes,
\[
 2\sum_{j=0}^{a}\widetilde z_j\leq 3d-3-t(s-1).
\]
This would suffice at each residual dimension $d\geq3$.
For a residual pair of size two, either a nonscalar Hermitian
combination has simple spectrum or both letters are scalar,
so the cyclic comparison finishes. The tensor estimate
\eqref{eq:specht-area} concerns minimum ranks in one algebra
filtration. The spaces $\widetilde Z_j$ instead impose relations
from a particular vector on the other input. No inequality
identifying the two sums has been established.

\subsection{The form of a first discrepancy beyond the conjectured length}
\label{sec:specht-discrepancy}

We now ask what a counterexample would have to look like at its
first distinguishing length. Work in the Hermitian alphabet with
a fixed order on the two letters. Write
$\Delta(w)=\tr w(H,K)-\tr w(\widetilde H,\widetilde K)$.
For inequivalent inputs let $N$ be the least length with a
nonzero difference, and choose the lexicographically least word
$w$ of that length with $\Delta(w)\ne0$. We count ordinary
contiguous factors of this word, without wrapping its end back
to its beginning.

\begin{lemma}[Ranks of the successive cuts]
\label{lem:specht-cuts}
Write $f_j$ for the number of distinct factors of length $j$ in
$w$, with $f_0=1$. Form the array of first differences at length
$N$ and cut its indices after the first $j$ letters. The ranks
of the resulting matrices satisfy
\begin{equation}
 h_j:=\rank\bigl(\Delta(uv)\bigr)_{|u|=j,\,|v|=N-j}
       =h_{N-j},\qquad
 f_j\leq h_j,\qquad \sum_{j=0}^N h_j\leq 2d^2 .
 \label{eq:specht-cuts}
\end{equation}
\end{lemma}
\begin{proof}
Cyclicity interchanges the two blocks of indices, transposing
the matrix. For each distinct factor $u$ choose one occurrence
$w=aub$ and the corresponding column $ba$. Its entry at $u$ is
$\Delta(w)$, while at every earlier word $u'$ of length $j$
the entry is $\Delta(au'b)=0$. Thus the columns are distinct
and give a triangular minor with diagonal $\Delta(w)$ when
ordered by their factors.

For the upper bound let $\mathcal D_j$ be the span of the pairs
of evaluations of words through length $j$ in
$M_d(\C)\oplus M_d(\C)$, with $\mathcal D_{-1}=0$.
For each word $v$ of length $N-j$, the linear functional
\[
 (A,\widetilde A)\longmapsto
 \tr\bigl(A v(H,K)\bigr)-\tr\bigl(\widetilde A
                 v(\widetilde H,\widetilde K)\bigr)
\]
vanishes on $\mathcal D_{j-1}$ by minimality of $N$.
All rows therefore factor through $\mathcal D_j/\mathcal D_{j-1}$,
so $h_j\leq\dim\mathcal D_j-\dim\mathcal D_{j-1}$.
Summing proves the assertion.
\end{proof}

This is the needed direction of
Khrystik's finite-word theorem \cite[Theorem~4.2]{KhrystikFinite}.
We give a proof using overlapping windows.
\begin{lemma}[A periodic middle in a finite word]
\label{lem:specht-windows}
Suppose a word $w$ of length $N$ satisfies $f_j\leq j$ for some
$1\leq j\leq\lfloor N/2\rfloor$. It has a factorization $w=ABC$
such that $B$ has a period $p\geq1$ and
\[
 |A|+p+|C|\leq f_j .
\]
A period $p$ means that letters of $B$ at distance $p$ agree
wherever both occur. It need not divide $|B|$.
\end{lemma}
\begin{proof}
Form a directed graph whose vertices are the distinct length-$j$
windows, with an arrow for each observed transition to the next
window. The sequence of windows visits $N-j+1>f_j$ vertices
counted with repetition, so some vertex lies on a directed cycle.
Call such vertices cyclic. Keep the portion of the walk from the
first visit to a cyclic vertex through the last visit to a cyclic
vertex. At the two ends continue indefinitely backwards and
forwards using cycles through those vertices. Adjacent windows
overlap in $j-1$ letters. Thus this extended walk spells a doubly
infinite sequence with at most $f_j$ distinct length-$j$ factors.

In this sequence the numbers of factors of consecutive lengths
are nondecreasing, starting at one for the empty word. Since
there are at most $j$ at length $j$, the counts at some two
lengths $i,i+1$ with $0\leq i<j$ agree. Each length-$i$ factor
then has a unique extension on the right and on the left, since
each has at least one and the total counts agree. For $i=0$
the sequence is constant. Otherwise the shift on these windows
is a permutation and the sequence follows one cycle. Its least
period $p$ is therefore at most $f_j$. In particular $j\geq p$,
and the sequence has exactly $p$ distinct length-$j$ windows.
Indeed two equal windows at different phases would identify two
cyclic shifts of a full period and give a smaller period.

All these $p$ windows are cyclic vertices of the original graph.
The visits omitted before and after the retained portion use
distinct noncyclic vertices, since any repeated vertex is on a
closed walk. If there are $a$ visits before and $c$ after,
then $a+p+c\leq f_j$. Deleting $a$ initial and $c$ terminal
letters of the original word leaves exactly the part spelled
by the retained windows, as required.
\end{proof}

\begin{theorem}[Necessary periodicity of a late first discrepancy]
\label{thm:specht-period}
Let $d\geq3$ and suppose $N\geq3d-2$. For the word $w$ chosen
above there is a factorization $w=ABC$ with $B$ of period $p$
such that
\begin{equation}
 \boxed{\quad 3\leq p,\qquad |A|+p+|C|\leq d,\qquad
             |B|\geq N-d+p\geq 2d-2+p .\quad}
 \label{eq:specht-period}
\end{equation}
In particular $B$ begins with at least
$1+\lfloor(2d-2)/p\rfloor$ consecutive copies of a length-$p$
word.
\end{theorem}
\begin{proof}
Put $J=\lfloor N/2\rfloor$. If $f_j\geq j+1$ for every
$1\leq j\leq J$, symmetry and \eqref{eq:specht-cuts} would give
\[
 2d^2\geq \sum_{j=0}^N h_j
 \geq\sum_{j=0}^N\min(j+1,N-j+1)
 =\left\lfloor\frac{(N+2)^2}{4}\right\rfloor>2d^2 .
\]
The last strict inequality follows from $N+2\geq3d$ and $d\geq3$.
Let $k$ be the first $1\leq j\leq J$ with $f_j\leq j$.

For $k\leq j\leq J$ we claim $f_j\geq k$. Otherwise
\cref{lem:specht-windows} gives a middle with
$l=|A|+p+|C|\leq f_j<k$. At length $l$ there are at most $p$
different windows contained in the middle, and at most
$|A|+|C|$ windows meeting either end. Thus $f_l\leq l$,
contradicting minimality. Combining this fact with the estimates
for $j<k$ and reflecting by $h_j=h_{N-j}$ gives
\begin{equation}
 \begin{aligned}
 h_j&\geq\min(j+1,k,N-j+1),\\
 2d^2&\geq\sum_{j=0}^N h_j
      \geq 2\sum_{i=1}^{k-1}i+k(N-2k+3)
       = k(N+2-k).
 \end{aligned}
 \label{eq:specht-factor-count}
\end{equation}
The function $x(N+2-x)$ increases on $[0,N/2]$, and at $x=d$
its value is at least $2d^2$. Thus $k\leq d$. This is a lower
bound on the ranks across the middle. Their constancy would
require a further argument.

Apply \cref{lem:specht-windows} at $j=k$. We obtain
$|A|+p+|C|\leq k$ and $|B|\geq N-k+p$. If $p=1$ or $2$,
then $|B|\geq2d-2+p\geq dp$, so $B$ contains $u^d$ for its
initial block $u$ of length $p$. Since $dp<N$, the first $d$
power traces of the two evaluations of $u$ agree. Newton's
identities give a common characteristic polynomial, even when
$u$ is not Hermitian. Cayley--Hamilton replaces $u^d$ on both
sides by the same combination of shorter words. Every resulting
trace difference vanishes, contradicting $\Delta(w)\ne0$.
This excludes both short periods. The number of full copies
follows by division by $p$.
\end{proof}

\begin{proposition}[Equality in the factor count]
\label{prop:specht-border}
Under the hypotheses of \cref{thm:specht-period}, let $k$ be the
least $1\leq j\leq\lfloor N/2\rfloor$ with $f_j\leq j$.
If $k=d$ then $N=3d-2$, both Hermitian pairs are irreducible,
and some common nonzero real direction of the pencil has exactly
two distinct eigenvalues on each input. Consequently, if no such
direction exists, then $|A|+p+|C|\leq d-1$ and
$|B|\geq 2d-1+p$ in \eqref{eq:specht-period}.
\end{proposition}
\begin{proof}
When $k=d$, equality holds throughout
\eqref{eq:specht-factor-count} and $N=3d-2$. The inequalities
in the proof of \cref{lem:specht-cuts} must all be equalities.
Thus $\mathcal D_N=M_d(\C)\oplus M_d(\C)$, so each pair generates
the full matrix algebra and acts irreducibly. Also
$\dim\mathcal D_2-\dim\mathcal D_1=h_2=3$. Hence the four
quadratic words satisfy a common nontrivial linear relation
modulo words of length at most one. Taking the Hermitian and
skew-Hermitian parts preserves the relation and at least one
part has a nonzero formal quadratic term. After division by
$\mathrm i$ in the skew-Hermitian case, the relation reads
\begin{equation}
 aH^2+b(HK+KH)+cK^2+\mathrm i\delta[H,K]+eH+fK+gI=0
 \label{eq:specht-quadratic}
\end{equation}
on both inputs with real coefficients. Consider the real binary
form $a x^2+2bxy+c y^2$.

\emph{A form admitting a nonzero real zero.}
Choose invertible real coordinates $X,Y$ for the letters with
the coefficient of $Y^2$ zero, using this zero as the $Y$
direction. Write primes for the transformed coefficients.
In the eigenspace decomposition of $X$, the off-diagonal equation
for distinct eigenvalues $x,y$ is
\[
 \bigl(b'(x+y)+f'+\mathrm i\delta'(x-y)\bigr)Y_{xy}=0 .
\]
If $\delta'\ne0$, or if $b'=0$ and $f'\ne0$, the letters commute,
contradicting irreducibility. If $\delta'=0$ and $b'\ne0$,
the only possible partner of $x$ is $y=-f'/b'-x$.
The spaces for each orbit of this reflection reduce both
letters. Irreducibility leaves a single pair of distinct
eigenvalues, since a scalar $X$ would commute with $Y$.
For the pair $x,y$ the diagonal equation is
\[
 (2b'x+f')Y_{xx}=-(a'x^2+e'x+g)I,\qquad
 2b'x+f'=b'(x-y)\ne0 ,
\]
and likewise for $y$. The diagonal blocks are scalar. Singular
value decomposition of $Y_{xy}$ now splits both letters into
blocks of size at most two, including the kernel directions.
This contradicts $d\geq3$.

The remaining possibility is $b'=\delta'=f'=0$. Since the
quadratic part is nonzero, $a'\ne0$ and
$a'X^2+e'X+gI=0$. Thus $X$ has at most two eigenvalues.
It cannot be scalar on either input, proving the asserted
two-eigenvalue conclusion in this case.

\emph{A definite form.}
After a sign change if needed, a real linear change of letters
and translations by scalars complete the squares and give
\[
 X^2+Y^2+\mathrm i\delta'[X,Y]=c'I .
\]
These operations preserve irreducibility. Setting
$Z=X+\mathrm iY$ gives
\[
 (1+\delta')Z^\dagger Z+(1-\delta')ZZ^\dagger=2c'I .
\]
The two products have the same eigenvalues. Subtracting their
common mean $c'I$ from each leaves two matrices of equal
Frobenius norm whose weighted sum is zero. If $\delta'\ne0$,
the two weights have different absolute values. Both centered
matrices therefore vanish, so $Z$ is normal and $X,Y$ commute.
If $\delta'=0$, then $X^2=c'I-Y^2$ commutes with both letters,
as does $Y^2$. Both are scalar by irreducibility. The
anticommutator also commutes with both letters, since
$[X,XY+YX]=[X^2,Y]$ and $[Y,XY+YX]=[Y^2,X]$, so it too is
scalar. For an eigenvector $v$ of $X$, the nonzero space
$\Span\{v,Yv\}$ is then invariant under both letters. Its
dimension is at most two, again impossible. This finishes the
case analysis. If $k<d$, the stronger length estimate follows
from $|B|\geq N-k+p$.
\end{proof}

\paragraph{What remains open.}
The two estimates address different difficulties in
\eqref{eq:specht-conjecture}.
\begin{enumerate}
\item \emph{Short products in repeated eigenspaces.}
The weighted sum in \eqref{eq:specht-area} is linear in $d$.
To use it for a sharp trace test one needs a construction of
matched projections, or an equivalent comparison of cyclic
spaces, whose total cost includes every intervening projector
and the final Gram and generator tests. The present estimate
\eqref{eq:specht-degree} can still charge order $d$ for each
balanced split.
\item \emph{Long periodic factors.}
For $p\geq3$ the lower bound $2d-2+p$ on $|B|$ can be less than
$dp$. The $d$th power needed for the preceding Cayley--Hamilton
argument is then not guaranteed, and the power traces are
automatically available only when $dp<N$. Even in the borderline
case, a quadratic identity for $X$ alone leaves the diagonal
blocks of $Y$ free. The existence of a two-eigenvalue direction
does not imply that a \emph{maximizing} direction has two
eigenvalues.
\end{enumerate}
Neither argument excludes every first discrepancy of length
$N\geq3d-2$. The proved unrestricted estimates are the lower
bound of \cref{thm:specht-exact} and the upper bound
\eqref{eq:specht-log}. The latter applies to the two-letter
comparisons \eqref{eq:search-J-trace}, \eqref{eq:UA-trace} and
\eqref{eq:VT-trace}. The four-letter comparisons continue to
use the paired-span argument of \cref{prop:new-word-tests}.

\chapter{Supporting arguments for the classification}
\label{chap:technical-support}
The hierarchy uses several different ways to prescribe a witness.
The distinctions are especially visible on a repeated eigenspace,
for a fixed metric and for a two-level Hamiltonian. This appendix
gives alternative tests and constructions in these cases and proves
the small quaternionic reductions used in the branch comparisons.

\section{Testing diagonalizability in a matrix family}
\label{sec:support-cofactors}
The cofactor method of \cite{Weigert} and the polynomial test in
\cref{chap:classification} use different greatest common divisors.
For $A\in M_n(\C)$ let
\begin{equation}
 d_A(t)=\gcd\{\operatorname{adj}(tI-A)_{ij}:1\leq i,j\leq n\}.
\end{equation}
The identity
\begin{equation}
 (tI-A)^{-1}=\frac{\operatorname{adj}(tI-A)}{\chi_A(t)}
\end{equation}
shows that the least common denominator of the entries after
cancellation is $\chi_A/d_A$. Indeed the cofactor gcd divides
$\chi_A$ by expansion of the determinant along a row. A scalar
polynomial clears the matrix denominator in one basis precisely
when it clears it in every basis. In a Jordan block of length
$m$ with nilpotent part $N_m$, one has
\begin{equation}
 (tI-J_m(\lambda))^{-1}
 =\sum_{r=0}^{m-1}\frac{N_m^r}{(t-\lambda)^{r+1}}.
\end{equation}
Its highest pole order is $m$. Taking the maximum block size at each
eigenvalue proves
\begin{equation}
 m_A=\chi_A/d_A,\qquad
 A\text{ diagonalizable}\ \Longleftrightarrow\ \gcd(m_A,m_A')=1.
\end{equation}
A repeated root of $\chi_A$ alone therefore does not test
diagonalizability. In general the gcd of the cofactor entries
differs from $\gcd(\chi_A,\chi_A')$.

The test in the main text uses
$q=\chi_A/\gcd(\chi_A,\chi_A')$. Because $q$ contains each distinct
eigenvalue exactly once,
\begin{equation}
 q(A)=0\ \Longleftrightarrow\ m_A\mid q
 \ \Longleftrightarrow\ m_A\text{ is square-free}.
\end{equation}
The two tests are therefore equivalent in exact arithmetic. Neither
requires numerical roots or eigenvectors. Reality of the roots
is a separate test.

\paragraph{Specialization of parameters.}
Consider the analytic family
\begin{equation}
 H(t)=tQ,\qquad Q=\begin{pmatrix}\mathrm{i}&1\\1&-\mathrm{i}\end{pmatrix},\quad
 t\in\R,\qquad \mathcal{P}=\begin{pmatrix}0&1\\1&0\end{pmatrix}.
\end{equation}
It has the fixed parity symmetry $H(t)\mathcal{P}=\mathcal{P}\left(H(t)\right)^{*}$.
Since $Q\ne0$ and $Q^2=0$, its minimal polynomial is
\begin{equation}
 m_{H(t)}(x)=\begin{cases}x,&t=0,\\x^2,&t\ne0.\end{cases}
\end{equation}
Consequently the defective parameter set is $\R\setminus\{0\}$.
A polynomial vanishing on that set also vanishes at zero.
Thus even for a fixed parity, defectiveness along an analytic
family need not be the zero set of a single polynomial.
When using polynomial inputs, a branch on which a common divisor
has fixed degree can lose this property at a specialization.
One must retain nonvanishing conditions on pivots and leading
coefficients and test the exceptional specializations separately.

\paragraph{Computing the coefficients.}
The Hessenberg recurrence of \cite{Ipsen} offers one way to
compute $\chi_A$ without computing the roots.
For an upper Hessenberg $H$ let $p_i(t)=\det(tI-H_i)$ on its leading
$i\times i$ block and $p_0=1$. Expansion along the last column gives
\begin{equation}
 p_i(t)=(t-h_{ii})p_{i-1}(t)
 -\sum_{m=1}^{i-1}h_{i-m,i}
       \left(\prod_{j=i-m}^{i-1}h_{j+1,j}\right)p_{i-m-1}(t).
 \label{eq:ipsen-hessenberg-recursion}
\end{equation}
In the symmetric tridiagonal case this reduces to
$p_i=(t-\alpha_i)p_{i-1}-\beta_i^2p_{i-2}$.
In the general recurrence, deleting the last column and row
$i-m$ leaves the first $i-m-1$ rows and columns as one diagonal
block and an upper triangular block with diagonal entries
$-h_{j+1,j}$ as the other. The cofactor sign cancels the
$m$ minus signs there. The remaining sign comes from
$-h_{i-m,i}$ in the deleted column. Comparing coefficients
requires no division by a subdiagonal entry. Computing only a
few coefficients can lower the cost after reduction to Hessenberg
form. The conditioning of the requested coefficients remains
relevant for floating-point evaluation.

\section{Metric choices and their constraints}
\label{sec:support-metrics}

\subsection{All metrics in an eigenbasis}
Let $A=VDV^{-1}$ with $D$ diagonal. In the convention of
\cref{thm:pseudo}, all invertible Hermitian intertwiners have
the form $\eta=(V^{-1})^\dagger WV^{-1}$ with $D^\dagger W=WD$.
In entries this reads $(\lambda_i^*-\lambda_j)W_{ij}=0$.
On a real eigenspace $W$ is any invertible Hermitian matrix.
A nonreal eigenvalue needs a conjugate partner of the same
multiplicity $m$, with combined block
\begin{equation}
 W=\begin{pmatrix}0&C\\C^\dagger&0\end{pmatrix},\qquad C\in\GL(m,\C).
\end{equation}
The two off-diagonal blocks are adjoints of one another.
For example,
\begin{equation}
 A=\begin{pmatrix}\mathrm{i}&0\\0&-\mathrm{i}\end{pmatrix},\qquad
 \eta=\begin{pmatrix}0&\mathrm{i}\\-\mathrm{i}&0\end{pmatrix}.
\end{equation}
Then $\eta=\eta^\dagger=\eta^{-1}$ and $A^\dagger\eta=\eta A$.
The individual off-diagonal scalars are nonreal.
On each real eigenspace the inertia of the form is preserved
under every change of basis in that eigenspace. For instance, let
\begin{equation}
 A=\begin{pmatrix}1&1\\0&2\end{pmatrix},\qquad
 \eta=\begin{pmatrix}1&-1\\-1&0\end{pmatrix},\qquad
 v=\begin{pmatrix}1\\1\end{pmatrix}.
\end{equation}
Direct multiplication gives $A^\dagger\eta=\eta A$, $Av=2v$, and
\begin{equation}
 v^\dagger\eta v=-1,\qquad
 (zv)^\dagger\eta(zv)=-|z|^2\quad(z\ne0).
\end{equation}
The negative sign persists for every nonzero rescaling.

For existence one may freely choose the identity block on each real
eigenspace and $C=I_m$ for each conjugate pair \cite{MostafI}.
With all eigenvalues real this choice gives the positive metric
$\eta=(VV^\dagger)^{-1}$ \cite{MostafII}. Its inverse solves
the equation with the factors interchanged. Indeed, with
$A=\left(\begin{smallmatrix}1&1\\0&2\end{smallmatrix}\right)$
and $V=\left(\begin{smallmatrix}1&1\\0&1\end{smallmatrix}\right)$
one obtains
\[
 VV^\dagger=\begin{pmatrix}2&1\\1&1\end{pmatrix},
 \qquad (VV^\dagger)^{-1}=\begin{pmatrix}1&-1\\-1&2\end{pmatrix}.
\]
Only the second satisfies $A^\dagger\eta=\eta A$.

Even without diagonalizability a second metric takes the form
$\eta g$. For invertible $g$,
\[
 (\eta g)^\dagger=\eta g,\qquad A^\dagger\eta g=\eta g A
 \quad\Longleftrightarrow\quad
 g^\dagger\eta=\eta g,\qquad Ag=gA .
\]
This follows by using $A^\dagger\eta=\eta A$ and cancelling
$\eta$. The distinct condition $g^\dagger\eta g=\eta$ permits
$g=\mathrm i I$, for which $\eta g$ is skew-Hermitian.
Imposing both equations on $g$ forces $g^2=I$.

\subsection{Positive factors and a common metric}
Let $H=T^{-1}DT$ with $D$ Hermitian and $T=U\rho$ the
polar decomposition of an invertible matrix. Then $h=U^\dagger DU$
is Hermitian, $H=\rho^{-1}h\rho$ and $\rho^2=T^\dagger T$ is a
positive metric. The parametrization in \cite[Sec.~3]{MostafMetric2008}
follows from one commutator.
For any positive Hermitian $S$ set $\eta'=\rho S\rho$.
Then
\[
 H^\dagger\eta'-\eta'H=\rho[h,S]\rho.
\]
Congruence preserves positivity and has inverse
$S=\rho^{-1}\eta'\rho^{-1}$. Therefore
\begin{equation}
 \{\eta'>0:H^\dagger\eta'=\eta'H\}
 =
 \{\rho S\rho:S>0,\ [S,h]=0\}.
\end{equation}
For a spectral decomposition
$h=V(\bigoplus_a\lambda_a I_{m_a})V^\dagger$
with distinct $\lambda_a$, the full answer is
\[
 S=V\Bigl(\bigoplus_a S_a\Bigr)V^\dagger,\qquad S_a>0.
\]
The metric cone has real dimension $\sum_a m_a^2$.
For simple spectrum, $S=f(h)$ for a polynomial interpolating
arbitrary positive eigenvalues. For repeated spectrum, the
positive blocks $S_a$ need not be scalar, so functions of
$h$ alone do not exhaust the metrics.

The two factorizations in \cite[Eqs.~(14)--(21)]{MostafMetric2008}
can be made explicit. To construct a factor
$F$ with $F^\dagger F=S$ and
$F^\dagger=\rho^{-1}F\rho$, for arbitrary $\rho,S>0$ put
\[
 C=(\rho S\rho)^{1/2},\qquad F=C\rho^{-1}.
\]
Then
\[
 F^\dagger F=\rho^{-1}C^2\rho^{-1}=S,\qquad
 F^\dagger=\rho^{-1}C=\rho^{-1}F\rho.
\]
In fact $F\rho=C>0$. The factorization works even when
$[S,h]\ne0$, although the corresponding $\rho S\rho$ is then
not a metric for $H$. For the second factorization put
\[
 \sigma=S^{1/2},\qquad
 D_1=(\sigma\rho^2\sigma)^{1/2},\qquad B=\sigma^{-1}D_1.
\]
Directly,
\[
 B^\dagger=D_1\sigma^{-1}=\sigma B\sigma^{-1},\qquad
 BB^\dagger=\sigma^{-1}D_1^2\sigma^{-1}=\rho^2.
\]
Alternatively $U=FS^{-1/2}$ is unitary and $B=\rho U$ works.
Indeed, use
$F=U\sigma$ and $F\rho=\rho F^\dagger$ to obtain
\[
 U\sigma\rho=\rho\sigma U^\dagger
 \ \Longrightarrow\ 
 \sigma\rho U=U^\dagger\rho\sigma
 \ \Longrightarrow\ 
 B^\dagger=\sigma B\sigma^{-1}.
\]
Conversely $BB^\dagger=\rho^2$ makes
$U=\rho^{-1}B$ unitary for square finite matrices, and this
calculation reverses to give $F^\dagger=\rho^{-1}F\rho$ for
$F=U\sigma$.
For a concrete check with noncommuting $\rho,S$, take
\[
 \rho=\begin{pmatrix}2&1\\1&2\end{pmatrix},\qquad
 S=\diag(1,4),\qquad h=\diag(1,2).
\]
Then $H=\rho^{-1}h\rho$ has base metric $\rho^2$, and
\[
 \eta'=\rho S\rho=\begin{pmatrix}8&10\\10&17\end{pmatrix},
 \quad
 F=\frac1{\sqrt{37}}\begin{pmatrix}6&2\\-1&12\end{pmatrix},
 \quad
 B=\frac1{\sqrt{37}}\begin{pmatrix}11&8\\4&13\end{pmatrix}.
\]
They satisfy all the preceding identities exactly.

\paragraph{A family of observables.}
The common-metric problem of \cite{Scholtz} asks whether
there is one positive metric satisfying
\begin{equation}
 A_j^\dagger\eta=\eta A_j\quad\hbox{for every }j,\qquad\eta>0.
\end{equation}
It is equivalent to simultaneous similarity of the whole family to
Hermitian matrices by the same $\eta^{1/2}$. Individual real spectra
and individual diagonalizability are insufficient. For example,
\begin{equation}
 A_1=\diag(1,2),\qquad A_2=\begin{pmatrix}0&1\\0&1\end{pmatrix}
\end{equation}
are individually quasi-Hermitian. The first metric equation forces
$\eta=\diag(a,b)$. The second forces $a=0$, contradicting positivity.

If $\eta_1,\eta_2>0$ both work, then
$C=\eta_1^{-1}\eta_2$ commutes with every $A_j$. An irreducible complex
observable family has scalar commutant, so $\eta_2=c\eta_1$, $c>0$.
Conversely, after transforming by $\eta_1^{1/2}$, a reducible Hermitian
family has a nontrivial orthogonal reducing projection $E$.
Then
$\eta_1^{1/2}(I+\epsilon E)\eta_1^{1/2}$, $\epsilon>0$, supplies
distinct compatible metrics. These arguments justify uniqueness up to
scale under the irreducibility hypothesis in the finite setting.

For one compatible $H$, its weighted Rayleigh quotient is
\begin{equation}
 R_\eta(v)=\frac{v^\dagger\eta Hv}{v^\dagger\eta v}
 =\frac{w^\dagger h w}{w^\dagger w},\qquad
 w=\eta^{1/2}v,\quad h=\eta^{1/2}H\eta^{-1/2}.
\end{equation}
The ordinary Hermitian variational principle therefore transfers to
the weighted problem, including the transformation of the trial
subspace. For several observables this construction has to use
one and the same change of variables.

\subsection{A logarithm with a prescribed indefinite metric}
For the pseudo-unitary matrices of \cite{MostafPseudoUnitary}
one may also keep the metric fixed while passing to a generator.
Let $\eta$ be an invertible Hermitian matrix. For every
$V$ with $V^\dagger\eta V=\eta$ there exists an $H$ such that
\[
 V=\exp(\mathrm iH),\qquad H^\dagger\eta=\eta H.
\]
Write $X^\sharp=\eta^{-1}X^\dagger\eta$. Then
$V^\sharp=V^{-1}$. Choose a real $\theta$ so that
$W=\mathrm{e}^{-\mathrm i\theta}V$ has no eigenvalue on the negative
real axis. There are only finitely many forbidden arguments,
and $W^\sharp=W^{-1}$. The principal logarithm on the slit plane
satisfies $\log(z^*)=(\log z)^*$ and $\log(z^{-1})=-\log z$.
Analytic matrix functions respect similarity and adjunction
with these conjugation rules. Equivalently the identities hold
for all derivatives needed on every Jordan block. Consequently
\[
 (\log W)^\sharp=\log(W^\sharp)=\log(W^{-1})=-\log W.
\]
Take $H=\theta I-\mathrm i\log W$. This proves the assertion
without changing $\eta$. It concerns the full pseudo-unitary
group and imposes no tracelessness constraint on the logarithm.

\section{Three two-dimensional witness constructions}
\label{sec:support-two}
The two-dimensional equalities in \cref{thm:hierarchy-complete}
can be obtained from different normalizations of the intertwiner.
Only the parity construction has to preserve the original real
coordinates.

\subsection{The Pauli construction}
To see the strict separation in \cite[Eq.~(102)]{Deng}, set
\begin{equation}
\begin{gathered}
 J=\begin{pmatrix}0&1\\-1&0\end{pmatrix},\qquad
 F=\begin{pmatrix}0&1\\1&0\end{pmatrix},\qquad
 Z=\diag(1,-1),\\
 A=J+\mathrm{i}F=\begin{pmatrix}0&1+\mathrm{i}\\-1+\mathrm{i}&0\end{pmatrix}.
\end{gathered}
 \label{eq:app-direct-counterexample}
\end{equation}
Since $A^\dagger=-A$ and $ZA=-AZ$,
\begin{equation}
 Z^\dagger=Z,\qquad Z^2=I,\qquad A^\dagger Z=ZA.
\end{equation}
Thus $A\in\mathcal J$. Also $A^2=-2I$, so its eigenvalues are
$\pm \mathrm{i}\sqrt2$ and are simple.

Suppose a real involution $\mathcal{P}$ implemented PT symmetry. Separating real
and imaginary parts of $A\mathcal{P}=\mathcal{P}A^{*}$ gives
\begin{equation}
 \mathcal{P}J=J\mathcal{P},\qquad \mathcal{P}F=-F\mathcal{P}.
\end{equation}
Every real matrix commuting with $J$ is $\mathcal{P}=aI+bJ$. Because $JF=-FJ$,
the second equation becomes $2aF=0$, hence $a=0$. Therefore
\begin{equation}
 \mathcal{P}^2=b^2J^2=-b^2I\ne I\qquad(b\in\R).
\end{equation}
This rules out every real involutory parity.

\begin{proposition}[Adjoint witnesses at size two]
For $n=2$, the classes satisfy \cite[Appendix~B]{Deng}
\begin{equation}
 \boxed{\PP\subsetneq\mathcal J=\GG=\CC\qquad(n=2).}
 \label{eq:app-corrected-two}
\end{equation}
\end{proposition}
\begin{proof}
In two dimensions a nonreal eigenvalue and its conjugate each have
multiplicity one whenever the characteristic polynomial is real.
There is no room for mismatched conjugate Jordan blocks. If the
eigenvalues are real, their Jordan form is itself real. Thus
$\CC=\GG$ by \cref{thm:antilinear}.

To prove $\CC\subseteq\mathcal J$, write the general complex matrix as
\begin{equation}
 A=aI+(\mathbf h+\mathrm{i}\mathbf g)\cdot\boldsymbol\sigma,
 \qquad a\in\C,\quad \mathbf h,\mathbf g\in\R^3.
\end{equation}
Real characteristic coefficients imply $a\in\R$ and
$\mathbf h\cdot\mathbf g=0$, since
\begin{equation}
 \det A=a^2-|\mathbf h|^2+|\mathbf g|^2
              -2\mathrm{i}\,\mathbf h\cdot\mathbf g.
\end{equation}
For a real unit vector $\mathbf n$, the matrix
$\eta=\mathbf n\cdot\boldsymbol\sigma$ is Hermitian and satisfies
$\eta^2=I$. Using the Pauli identities, its metric equation is
\begin{equation}
 A^\dagger\eta-\eta A
 =2\mathrm{i}(\mathbf h\times\mathbf n)\cdot\boldsymbol\sigma
       -2\mathrm{i}(\mathbf g\cdot\mathbf n)I=0.
\end{equation}
If $\mathbf h\ne0$, take $\mathbf n=\mathbf h/|\mathbf h|$. If
$\mathbf h=0$, choose any unit $\mathbf n$ perpendicular to $\mathbf g$.
This proves $\CC\subseteq\mathcal J$. The reverse inclusion follows
from pseudo-Hermiticity. Finally $\PP\subseteq\GG$ by \cref{thm:pseudo},
and \eqref{eq:app-direct-counterexample} makes the inclusion strict.
\end{proof}
All four classes have maximal real dimension six. Their equal
dimensions leave room for a strict inclusion.

\paragraph{A further example on the defective real-spectrum boundary.}
Let $N=\left(\begin{smallmatrix}0&1\\0&0\end{smallmatrix}\right)$ and
\begin{equation}
 B=(1+\mathrm{i})N,\qquad
 \eta_B=\frac1{\sqrt2}
 \begin{pmatrix}0&1+\mathrm{i}\\1-\mathrm{i}&0\end{pmatrix}.
\end{equation}
Then $B^2=0$, $B\ne0$, and
\begin{equation}
 \eta_B^\dagger=\eta_B,\qquad \eta_B^2=I,\qquad
 B^\dagger\eta_B=\eta_B B.
\end{equation}
Thus $B\in\RR\cap\mathcal J$, but $B\notin\QQ$. Its real and imaginary
parts are both $N$. Any real intertwiner would have to satisfy
$\mathcal{P}N=N\mathcal{P}$ and $\mathcal{P}N=-N\mathcal{P}$, giving $\mathcal{P}N=0$. It cannot be invertible. Hence
$B\notin\PP$. This separates the classes even when all eigenvalues
are real, if defects are admitted.

\subsection{Schur coordinates for two unitary witnesses}
For the equalities $\GG=\US=\mathcal J$ in dimension two,
compare \cite[Theorem~2.4]{MontagKunst}. One can construct
the two unitary witnesses in a common Schur basis.
Schur reduction of $A\in\GG$ at size two, followed by a diagonal
phase, gives $T=\left(\begin{smallmatrix}a&r\\0&b\end{smallmatrix}\right)$
with $r\ge0$. If $a,b$ are real, $T$ commutes with conjugation.
If $b=a^*$, $a\notin\R$, write $d=\operatorname{Im}a$.
Then
\[
 U_0=\frac1{\sqrt{r^2+4d^2}}
 \begin{pmatrix}r&-2\mathrm i d\\-2\mathrm i d&r\end{pmatrix}
\]
is symmetric unitary and $TU_0=U_0T^*$. In the latter case
$TF_2=F_2T^\dagger$ with $F_2$ the reversal. In the real case
the real symmetric matrix
$\left(\begin{smallmatrix}a-b&r\\r&b-a\end{smallmatrix}\right)$
intertwines $T$ and $T^\dagger$ and squares to
$((a-b)^2+r^2)I$. Normalize it unless $T$ is scalar, when $I$
works. Under $A=QTQ^\dagger$ transport the two witnesses by
$U\mapsto QUQ^{\mathsf T}$ and $W\mapsto QWQ^\dagger$.
These two transformation laws explain why one cannot read
off the existence of a real parity from a Schur form in
arbitrary unitary coordinates.

\subsection[Real parity for quasi-Hermitian matrices in dimension two]{Real parity for diagonalizable matrices with real spectrum in dimension two}
For clarity we give two constructions of
\begin{equation}
 \QQ\subseteq\PP\qquad(n=2).
 \label{eq:wrsta-Q-in-P}
\end{equation}
The first uses the eigenlines as in \cite[Appendix~B]{Deng}.
Take an eigenbasis $v_j=(x_j,y_j)^{\mathsf T}$ with
real eigenvalues. For a real traceless matrix
$M=\left(\begin{smallmatrix}a&b\\c&-a\end{smallmatrix}\right)$,
collinearity of $M v_j^*$ with $v_j$ imposes one real equation,
\[
 c|x_j|^2-2a\,\operatorname{Re}(x_jy_j^*)-b|y_j|^2=0.
\]
The two equations have a nonzero solution. Write $Mv_j^*=\alpha_jv_j$.
At least one $\alpha_j$ is nonzero since the $v_j^*$ form a basis.
As $M$ is real, $M^2v_j=|\alpha_j|^2v_j$, while $M^2=(a^2+bc)I$.
Thus $a^2+bc>0$, and $\mathcal P=M/\sqrt{a^2+bc}$ is a real
involution satisfying $A\mathcal P=\mathcal P A^*$ on both $v_j^*$.
The construction includes scalar matrices.

The second construction uses the original entries. Apart from
the scalar case, already settled,
the eigenvalues are distinct, say $a\pm\Delta$, with $a\in\R$ and
$\Delta>0$. Write
\begin{equation}
 A=aI+B+\mathrm{i}Y,\qquad B,Y\in M_2(\R),\qquad \tr B=\tr Y=0.
\end{equation}
Reality of the characteristic polynomial and the two-dimensional
Cayley--Hamilton identity imply
\begin{equation}
 BY+YB=0,\qquad B^2=bI,\quad Y^2=yI,\qquad b-y=\Delta^2>0.
\end{equation}
If $B\ne0$, necessarily $b>0$. Indeed, for $b<0$ a real basis puts
$B$ in the form $\kappa\left(\begin{smallmatrix}0&1\\-1&0\end{smallmatrix}\right)$.
Anticommutation then forces
$Y=\left(\begin{smallmatrix}d&e\\e&-d\end{smallmatrix}\right)$, so
$y=d^2+e^2\geq0$, contradicting $b-y>0$. For $b=0$ and $B\ne0$, a
real basis puts $B=N_2$. Anticommutation forces
$Y=\left(\begin{smallmatrix}d&e\\0&-d\end{smallmatrix}\right)$ and
again $y\geq0$, a contradiction. Thus
\begin{equation}
 \mathcal{P}=B/\sqrt b
\end{equation}
is a real involution commuting with $B$ and anticommuting with $Y$.
If $B=0$, then $Y^2=-\Delta^2I$. For any nonzero real $v$, the pair
$(v,Yv)$ is a real basis. Define $\mathcal{P}v=v$, $\mathcal{P}(Yv)=-Yv$. This real
involution anticommutes with $Y$ and proves
\eqref{eq:wrsta-Q-in-P}. In dimensions three and higher that inclusion
already fails for Hermitian matrices, as \cref{ex:hermitian-triangle}
shows.

\section{Jordan chains under symmetry and metric constraints}
\label{sec:support-chains}
An involutory antilinear symmetry pairs chains at conjugate
eigenvalues. Two other symmetries used in non-Hermitian
classification impose stronger multiplicity conditions
\cite{Scolarici,Kawabata,ZhouLee}. The distinction persists
when the eigenvectors fail to span.

\paragraph{An antilinear map of square $-I$.}
Let $\Theta$ commute with $H$ and satisfy $\Theta^2=-I$.
It carries a Jordan chain at $\lambda$ to one at $\lambda^*$.
For $\lambda\in\R$, write $d_j=\dim_\C\ker(H-\lambda I)^j$
and $d_0=0$. Every such kernel is $\Theta$-invariant. In a
basis of the kernel the coefficient $S$ satisfies
$SS^*=-I_{d_j}$, so $|\det S|^2=(-1)^{d_j}$. Thus $d_j$ is
even. Taking the difference between two consecutive first
differences gives the number of blocks of exact size $j$,
\[
 c_j=2d_j-d_{j-1}-d_{j+1}.
\]
Each $c_j$ is even. Conversely, pair the real chains of each
size and use $\Theta e_i=f_i$, $\Theta f_i=-e_i$ with conjugate
coefficients. The same signed exchange between each pair of
conjugate nonreal chains gives a commuting map of square $-I$.
This proves the finite-dimensional criterion of
\cite[Theorem~4]{Scolarici} without requiring orthogonality.
Even algebraic and geometric multiplicities alone would admit
$J_3(0)\oplus J_1(0)$, whose squared kernel has dimension three.

\paragraph{A skew-symmetric transpose witness.}
The eigenvector pairing used in Kramers arguments has to be
replaced by a chain argument at defects. For example, let
$N_2=\left(\begin{smallmatrix}0&1\\0&0\end{smallmatrix}\right)$ and put
\begin{equation}
 h=I_4+\diag(N_2,N_2^{\mathsf{T}}),\qquad
 c=\begin{pmatrix}0&I_2\\-I_2&0\end{pmatrix}.
\end{equation}
Then $hc=ch^{\mathsf{T}}$, $c^{\mathsf{T}}=-c$ and $h$ is invertible.
Its ordinary left and right eigenspaces pair to zero, so the
eigenvectors cannot form biorthonormal pairs. Instead, for any invertible
$c$ satisfying
$hc=ch^{\mathsf{T}}$ and $c^{\mathsf{T}}=-c$,
\begin{equation}
 [(h-\lambda I)^jc]^{\mathsf{T}}=-(h-\lambda I)^jc\qquad(j\ge1).
\end{equation}
Every complex skew-symmetric matrix has even rank. Since $c$ is
invertible, the dimension and every nullity of $(h-\lambda I)^j$ are
even. Consecutive nullity differences count the blocks of size at least
$j$, and a second difference counts blocks of size exactly $j$.
Thus \emph{each Jordan-block size occurs an even number of times at
each eigenvalue}, including complex eigenvalues and exceptional points.
This distinguishes transpose symmetry with a skew coefficient
from the preceding antilinear condition, which only enforces
the even counts at real eigenvalues.

\paragraph{A fixed indefinite metric.}
If $(H-\lambda I)v=u\ne0$ and $(H-\lambda I)u=0$ with
$\lambda$ real and $H^\dagger\eta=\eta H$, then for every
$w\in\ker(H-\lambda I)$ one has
$w^\dagger\eta u=((H-\lambda I)w)^\dagger\eta v=0$.
In particular the head of a nontrivial Jordan chain is null.
A size-one chain at the same eigenvalue can still have positive
norm. For $H=N_2\oplus[0]$ and $\eta=F_2\oplus[1]$ the
eigenvectors $e_1,e_3$ have respective squared forms zero and
one. Even a basis consisting entirely of null vectors would
not imply semidefiniteness. In the $F_2$ block both coordinate
vectors are null, while $e_1-e_2$ has squared form $-2$.
Compare \cite{MostafJordan,MostafJordanErratum}.

\section{Two small quaternionic reductions}
\label{sec:quaternion-traces}
\subsection{Six trace invariants for two-by-two quaternionic matrices}
The adjoint comparison in \cref{prop:quaternion-adjoint-through-five}
uses \cite[Theorems~3.4--3.5]{DjokovicSmith}. To see how the
six traces work when a standard eigenvalue is real, order the
two standard eigenvalues as in the canonical form of that paper.
Write the canonical upper triangular matrix as
\[
 A=\begin{pmatrix}\alpha&z\\0&\beta\end{pmatrix},\qquad
 z=z_1+\mathbf j z_3,\quad z_1,z_3\ge0,\quad
 \operatorname{Im}\alpha,\operatorname{Im}\beta\ge0.
\]
The canonical convention sets $z_3=0$ if either eigenvalue
is real. With the reduced trace
$\operatorname{Tr}_{\mathbb H}A=2\operatorname{Re}\sum_i a_{ii}$, the first
four power traces determine the unordered standard eigenvalues,
and $\operatorname{Tr}_{\mathbb H}(AA^\dagger)$ determines $|z|$.
Indeed, the complex representation has the two conjugate
pairs of roots $\alpha,\alpha^*,\beta,\beta^*$, counted with
multiplicity. Its four power sums give the characteristic
polynomial by Newton's identities. Once these roots are known,
\[
 \tfrac12\operatorname{Tr}_{\mathbb H}(AA^\dagger)
 =|\alpha|^2+|\beta|^2+|z|^2 .
\]
For the final invariant the off-diagonal entry of $A^2$ is
$\alpha z+z\beta$. Its squared norm is
$|\alpha+\beta|^2 z_1^2+|\alpha^*+\beta|^2 z_3^2$ because
$\alpha\mathbf j=\mathbf j\alpha^*$ and the two complex
planes are orthogonal. Substituting $z_3^2=|z|^2-z_1^2$ yields
\[
 \tfrac12\operatorname{Tr}_{\mathbb H}
       \bigl(A^2(A^\dagger)^2\bigr)
 =|\alpha|^4+|\beta|^4+
 |\alpha+\beta^*|^2|z|^2+
 z_1^2(\alpha-\alpha^*)(\beta^*-\beta).
\]
If both imaginary parts are positive, the last coefficient is
$4\operatorname{Im}\alpha\operatorname{Im}\beta>0$ and determines $z_1^2$.
If either is zero, the canonical convention already gives
$z_1=|z|$ and $z_3=0$. Thus no division by a zero coefficient
is needed. All six traces are preserved by $A\mapsto A^\dagger$,
by reality of the reduced trace and cyclicity. The classification
by these invariants gives quaternionic unitary equivalence to
the adjoint, hence membership of the complex representative
in $\mathcal J$.

\subsection{Skew-Hamiltonian blocks through dimension six}
The small-block step in \cite[Lemma~6.2]{GarciaTener} has
a direct proof using the nonzero entries of one quaternionic
Hermitian matrix.

\begin{lemma}[Small skew-Hamiltonian matrices]
\label{lem:small-skew-hamiltonian}
Let $T=\Omega T^{\mathsf T}\Omega^{-1}$ have size $2m$ with
$1\leq m\leq3$, where
$\Omega=\left(\begin{smallmatrix}0&I_m\\-I_m&0\end{smallmatrix}\right)$.
Then $T$ is unitarily similar to $L\oplus L^{\mathsf T}$
for an $m\times m$ complex matrix $L$. In particular $T$ is
unitarily reducible and belongs to $\VS$.
\end{lemma}
\begin{proof}
Put
\[
 \Theta=\Omega K,\qquad
 H=\frac{T+T^\dagger}{2},\quad
 G=\frac{T-T^\dagger}{2\mathrm i}.
\]
The relation $T=\Omega T^{\mathsf T}\Omega^{-1}$ implies the same
relation for $H,G$. Since they are Hermitian, each commutes
with the antiunitary $\Theta$, for which $\Theta^2=-I$.
Diagonalize $H$ in an orthonormal paired basis
$v_1,\ldots,v_m,\Theta v_1,\ldots,\Theta v_m$.
Choose a unit eigenvector $v$ of $H$. Its partner $\Theta v$
lies in the same eigenspace and is orthogonal to $v$ because
$\Theta^2=-I$. The orthogonal complement of the pair is invariant
under both operators, so iteration gives the required basis.
Thus $H$ corresponds to a real diagonal quaternionic matrix,
and $G$ to a quaternionic Hermitian $m\times m$ matrix $(g_{ij})$.

For clarity, the standard complex representation is
\[
 \Phi(z+w\boldsymbol j)=
 \begin{pmatrix}z&w\\-w^*&z^*\end{pmatrix},\qquad z,w\in\C.
\]
On the graph of nonzero off-diagonal $g_{ij}$, a diagonal unit
quaternion change of basis makes the entries on any spanning
forest real positive. Specifically, if the unit at the parent
vertex is $a_i$, assign $a_j=g_{ij}^\dagger a_i/|g_{ij}|$
at the child, so that $a_i^\dagger g_{ij}a_j=|g_{ij}|$.
A graph on at most three vertices has at most one
remaining edge after choosing a spanning forest. A common unit
quaternion conjugation on its connected component preserves all
real tree entries and rotates the imaginary part of that one
remaining quaternion into a fixed complex plane. Consequently
\emph{all} entries of the transformed $G$ lie in one complex
subfield. If the graph has no cycle, the tree construction alone
suffices. Diagonal quaternionic Hermitian entries are real.

In the associated complex representation and after regrouping
the paired coordinates, this gives
\[
 H=\diag(D,D),\qquad G=\diag(B,B^*),\qquad
 D\text{ real diagonal},\quad B^\dagger=B.
\]
It follows that
\begin{equation}
 T=H+\mathrm iG\ \sim_u\
 (D+\mathrm iB)\oplus(D+\mathrm iB)^{\mathsf T}.
 \label{eq:GT-small-quaternion-reduction}
\end{equation}
The unitary equivalence in \eqref{eq:GT-small-quaternion-reduction}
gives the desired decomposition. Exchanging the two summands
is a symmetric unitary transpose witness, including when $L$
has multiple eigenvalues or is singular.
The diagonal involution $\diag(I_m,-I_m)$ in the final paired
coordinates commutes with $T$ and anticommutes with $\Theta$.
Returning to the original coordinates gives a nonzero Hermitian
$Q$ with $Q=\Omega Q^{\mathsf T}\Omega$. Indeed
$Q\Omega=-\Omega Q^*$ and $Q^*=Q^{\mathsf T}$.
This also gives an explicit nonzero element of the restricted
commutant in \cite[Eq.~(6.3)]{GarciaTener}.
\end{proof}

% Publication records and the numerical style are shared across the four editions.
\renewcommand{\bibname}{References}
\cleardoublepage
\phantomsection
\addcontentsline{toc}{chapter}{References}
\begingroup
\urlstyle{same}
% The submission includes the generated .bbl so it also builds in isolation.
\IfFileExists{../bibliography/matrix-amsplain.bst}{%
  \bibliographystyle{../bibliography/matrix-amsplain}%
  \bibliography{../bibliography/matrix-symmetries}%
}{\providecommand{\bibprefix}[1]{}
\providecommand{\bibsuffix}[1]{}

}
\endgroup

\end{document}